\documentclass[10pt]{article}
\newif\ifShowCrefLabels \ShowCrefLabelsfalse  %
\newif\iftocheadlink    \tocheadlinktrue      %

\usepackage[letterpaper, margin=1in,
  headheight=13pt, headsep=5mm]{geometry}
\usepackage{forest}
\useforestlibrary{edges}
\newsavebox{\pwcasetreeI}\newsavebox{\pwcasetreeII}\newdimen\pwcasetreeIwidth%

\usepackage{bm}
\usepackage{cancel}   

 \usepackage[pdftex, plainpages = false, pdfpagelabels,
                 bookmarks=false,
                 bookmarksopen = true,
                 bookmarksnumbered = true,
                 breaklinks = true,
                 linktocpage,
                 pagebackref,
                 colorlinks = true,
                 linkcolor = blue,
                 urlcolor  = blue,
                 citecolor = red,
                 anchorcolor = green,
                 hyperindex = true,
                 hyperfigures
                 ]{hyperref}

\usepackage{latexsym,url}
\usepackage{enumerate}
\usepackage[noadjust]{cite}
\usepackage{enumitem}
\usepackage{float}
\usepackage{mathtools}
\usepackage{enumitem}

\RequirePackage[T1]{fontenc}
\RequirePackage[utf8]{inputenc}
\usepackage[french,greek,catalan,spanish,english,]{babel}
\usepackage{alphabeta}
\usepackage[dvipsnames]{xcolor}
\usepackage{amssymb,amsmath,amsfonts,rotate,amsthm,xstring}
\usepackage{graphicx,algorithmic,algorithm}
\usepackage[]{datetime}
\usepackage{aliascnt}

\usepackage{tikz}
\usetikzlibrary{intersections,decorations.pathmorphing,shapes,decorations.pathreplacing,fit}

\tikzset{
	blackv/.style={circle,fill=black,inner sep=1.5pt},
	whitev/.style={circle,draw=black,fill=white,inner sep=1.5pt},
	ed/.style={line width=.55pt}
}

\usepackage{cleveref}
\usepackage{xspace}
\RequirePackage{stmaryrd}
\usepackage{textcomp}
\DeclareUnicodeCharacter{2192}{\ifmmode\to\else\textrightarrow\fi}
\DeclareUnicodeCharacter{2203}{\ensuremath\exists}
\DeclareUnicodeCharacter{183}{\cdot}
\DeclareUnicodeCharacter{2200}{\forall}
\DeclareUnicodeCharacter{2264}{\leq}
\DeclareUnicodeCharacter{2265}{\geq}
\DeclareUnicodeCharacter{8614}{\mathbin{\mapsto}}
\DeclareUnicodeCharacter{8656}{\Leftarrow}
\DeclareUnicodeCharacter{8657}{\Uparrow}
\DeclareUnicodeCharacter{8658}{\Rightarrow}
\DeclareUnicodeCharacter{8659}{\Downarrow}
\DeclareUnicodeCharacter{8669}{\rightsquigarrow}
\newcommand{\eqdef}{\stackrel{{\scriptsize\rm def}}{=}}
\DeclareUnicodeCharacter{8797}{\eqdef}
\DeclareUnicodeCharacter{8870}{\vdash}
\DeclareUnicodeCharacter{8873}{\Vdash}
\DeclareUnicodeCharacter{22A7}{\models}
\DeclareUnicodeCharacter{9121}{\lceil}
\DeclareUnicodeCharacter{9123}{\lfloor}
\DeclareUnicodeCharacter{9124}{\rceil}
\DeclareUnicodeCharacter{9126}{\rfloor}
\DeclareUnicodeCharacter{9655}{\triangleright}
\DeclareUnicodeCharacter{9665}{\triangleleft}
\DeclareUnicodeCharacter{9671}{\diamond}
\DeclareUnicodeCharacter{9675}{\circ}
\DeclareUnicodeCharacter{10178}{\bot}
\DeclareUnicodeCharacter{10214}{} %
\DeclareUnicodeCharacter{10215}{} %
\DeclareUnicodeCharacter{10229}{\longleftarrow}
\DeclareUnicodeCharacter{10230}{\longrightarrow}
\DeclareUnicodeCharacter{10231}{\longleftrightarrow}
\DeclareUnicodeCharacter{10232}{\Longleftarrow}
\DeclareUnicodeCharacter{10233}{\Longrightarrow}
\DeclareUnicodeCharacter{10234}{\Longleftrightarrow}
\DeclareUnicodeCharacter{10236}{\longmapsto}
\DeclareUnicodeCharacter{10238}{\Longmapsto} %
\DeclareUnicodeCharacter{10503}{\Mapsto}    %
\DeclareUnicodeCharacter{10971}{\mathrel{\not\hspace{-0.2em}\cap}}
\DeclareUnicodeCharacter{65294}{\ldotp}
\DeclareUnicodeCharacter{65372}{\mid}
\usepackage{lmodern}
\usepackage{amsmath,ifthen,eurosym}
\usepackage{wrapfig,cite}
\usepackage{latexsym,amssymb,url}
\usepackage{subcaption}
\usepackage{cleveref}
\usepackage{amsfonts}
\usepackage{amsmath}
\usepackage{amsthm}
\usepackage{cite}

\definecolor{chalkyellow}{RGB}{240, 200, 80}
\definecolor{chalkred}{RGB}{220, 80, 80}
\definecolor{chalkgreen}{RGB}{100, 200, 100}
\definecolor{chalkblue}{RGB}{100, 150, 220}

\newcommand{\genf}[1]{\mathsf{#1}}

\newcommand{\exten}[1]{\mathsf{ext}{#1}}

\newcommand{\Bcal}{\mathcal{B}}
\newcommand{\Ccal}{\mathcal{C}}
\newcommand{\Dcal}{\mathcal{D}}

\newcommand{\Gcal}{\mathcal{G}}
\newcommand{\Hcal}{\mathcal{H}}

\newcommand{\Scal}{\mathcal{S}}
\newcommand{\Tcal}{\mathcal{T}}
\newcommand{\Ucal}{\mathcal{U}}

\newcommand{\Xcal}{\mathcal{X}}

\renewcommand{\cref}[1]{\autoref{#1}}

\NewCommandCopy{\pwOriginalAutoref}{\autoref}
\DeclareRobustCommand{\autoref}[1]{%
  \ifShowCrefLabels
    \pwOriginalAutoref{#1}\allowbreak
    \textsuperscript{\violet{\sffamily\small\detokenize{#1}}}%
  \else
    \pwOriginalAutoref{#1}%
  \fi}

\newcommand{\seq}{\mathsf{seq}}
\newcommand{\dispg}[2]{\raisebox{-1ex}{\pwfigh{#1cm}{#2}}}
\newcommand{\dispgc}[2]{\vcenter{\hbox{\pwfigh{#1cm}{#2}}}}%

\iftocheadlink
\usepackage{fancyhdr}
\newsavebox{\headfitbox}
\newsavebox{\headlinebox}
\newlength{\headfitdots}
\newcommand{\headslotwidth}{\headwidth}
\newcommand{\headfit}[2]{%
	\begingroup
	\sbox\headfitbox{#2}%
	\ifdim\wd\headfitbox>#1\relax \footnotesize\sbox\headfitbox{#2}\fi
	\ifdim\wd\headfitbox>#1\relax \scriptsize\sbox\headfitbox{#2}\fi
	\ifdim\wd\headfitbox>#1\relax
		\settowidth{\headfitdots}{\textellipsis}%
		\setbox\headfitbox\vbox{\hsize\dimexpr#1-\headfitdots\relax
			\hyphenpenalty10000 \exhyphenpenalty10000
			\clubpenalty0 \widowpenalty0 \interlinepenalty0 \brokenpenalty0
			\clubpenalties 1 0 \widowpenalties 1 0 \interlinepenalties 1 0
			\rightskip 0pt plus 1fil\relax
			\noindent\strut#2\par}%
		\vfuzz=\maxdimen %
		\setbox\headlinebox\vsplit\headfitbox to 0pt
		\setbox\headlinebox\vbox{\unvbox\headlinebox
			\global\setbox\headfitbox\lastbox}%
		\hbox{\unhbox\headfitbox\unskip\textellipsis}%
	\else
		\usebox\headfitbox
	\fi
	\endgroup}
\newcounter{headsec}
\newcounter{headsubsec}
\makeatletter
\newcommand{\headsecmark}{\expandafter\@leftmark\firstmark\@empty\@empty}
\newcommand{\headsubsecmark}{\rightmark}
\newcommand{\headseclink}[1]{%
	\@ifundefined{headsec@href@#1}{}%
		{\hyperlink{\csname headsec@href@#1\endcsname}%
			{\headfit{\headslotwidth}{\csname headsec@num@#1\endcsname\enspace%
				\csname headsec@title@#1\endcsname}}}}
\newcommand{\headsubseclink}[1]{%
	\@ifundefined{headsubsec@href@#1}{}%
		{\hyperlink{\csname headsubsec@href@#1\endcsname}%
			{\headfit{\headslotwidth}{\csname headsubsec@num@#1\endcsname\enspace%
				\csname headsubsec@title@#1\endcsname}}}}
\renewcommand{\sectionmark}[1]{%
	\stepcounter{headsec}%
	\expandafter\gdef\csname headsec@title@\the\c@headsec\endcsname{#1}%
	\expandafter\xdef\csname headsec@num@\the\c@headsec\endcsname{\thesection}%
	\expandafter\xdef\csname headsec@href@\the\c@headsec\endcsname{\@currentHref}%
	\markboth{\protect\headseclink{\the\c@headsec}}{}}
\renewcommand{\subsectionmark}[1]{%
	\stepcounter{headsubsec}%
	\expandafter\gdef\csname headsubsec@title@\the\c@headsubsec\endcsname{#1}%
	\expandafter\xdef\csname headsubsec@num@\the\c@headsubsec\endcsname{\thesubsection}%
	\expandafter\xdef\csname headsubsec@href@\the\c@headsubsec\endcsname{\@currentHref}%
	\markright{\protect\headsubseclink{\the\c@headsubsec}}}
\renewcommand*{\@mkboth}[2]{\markboth{#1}{}}
\makeatother
\fi

\newcommand{\remove}[1]{}
\newcommand{\removed}[1]{#1}
\renewcommand{\square}{\raisebox{-.2ex}{\pwfigh{0.3cm}{square}}}
\renewcommand{\triangledown}{\raisebox{-.2ex}{\pwfigh{0.3cm}{downtriange}}}
\newcommand{\triangleup}{\raisebox{-.2ex}{\pwfigh{0.3cm}{uptriangle}}}
\newcommand{\cupall}{\pmb{\pmb{\bigcup}}}

\newcounter{func}

\newcommand{\funref}[1]{\hyperref[#1]{f_{\ref*{#1}}}} %

\newcounter{con}

\newcommand{\conref}[1]{\hyperref[#1]{c_{\ref*{#1}}}} %

\newtheorem{theorem}{Theorem}
\newaliascnt{lemma}{theorem}\newtheorem{lemma}[lemma]{Lemma}\aliascntresetthe{lemma}
\newaliascnt{proposition}{theorem}\newtheorem{proposition}[proposition]{Proposition}\aliascntresetthe{proposition}
\newaliascnt{observation}{theorem}\newtheorem{observation}[observation]{Observation}\aliascntresetthe{observation}
\newaliascnt{corollary}{theorem}\newtheorem{corollary}[corollary]{Corollary}\aliascntresetthe{corollary}

\newcommand{\hh}{\end{document}}

\usepackage{float}
\usepackage{tikz,pgf}
\usetikzlibrary{backgrounds}
\usetikzlibrary{calc,3d}
\usetikzlibrary{intersections,decorations.pathmorphing,shapes,decorations.pathreplacing,fit,shadows,fadings}

\definecolor{Lightgrey}{rgb}{.827, .827, .827}
\definecolor{mustard}{rgb}{1.0, 0.86, 0.35}
\definecolor{green-yellow}{rgb}{0.68, 1.0, 0.18}
\definecolor{Purple}{rgb}{.5,0,.5}
\definecolor{Violet}{rgb}{0.60546875,0.1484375,0.7109375}
\definecolor{darkorange}{rgb}{1.0, 0.55, 0.0}
\definecolor{MidnightBlack}{rgb}{0.1,0.1,.30}
\definecolor{MidnightBlue}{rgb}{0.1,0.1,0.78}
\definecolor{Black}{rgb}{0,0, 0}
\definecolor{Blue}{rgb}{0, 0 ,1}
\definecolor{Red}{rgb}{1, 0 ,0}
\definecolor{Darkgreen}{rgb}{0, .5 ,0}
\definecolor{White}{rgb}{1, 1, 1}
\definecolor{Grey}{rgb}{.6, .6, .6}
\definecolor{Mygreen}{rgb}{.0, .7, .0}
\definecolor{Yellow}{rgb}{.55,.55,0}
\definecolor{Mustard}{rgb}{1.0, 0.86, 0.35}
\definecolor{applegreen}{rgb}{0.55, 0.71, 0.0}
\definecolor{darkturquoise}{rgb}{0.0, 0.81, 0.82}
\definecolor{celestialblue}{rgb}{0.29, 0.59, 0.82}
\definecolor{green_yellow}{rgb}{0.68, 1.0, 0.18}
\definecolor{crimsonglory}{rgb}{0.75, 0.0, 0.2}
\definecolor{darkmagenta}{rgb}{0.30, 0.0, 0.30}
\definecolor{Magenta}{rgb}{1, 0.0, 1}
\definecolor{internationalorange}{rgb}{1.0, 0.31, 0.0}
\definecolor{ao}{rgb}{0.0, 0.5, 0.0}
\definecolor{awesome}{rgb}{1.0, 0.13, 0.32}
\definecolor{medium-blue}{rgb}{0,0,0.5}
\definecolor{darkred}{rgb}{0.7,0.15,0.15}
\definecolor{darkblue}{rgb}{0.15,0.15,0.4}

\newcommand{\blue}[1]{{\color{Blue}#1}}
\newcommand{\red}[1]{{\color{Red}#1}}
\newcommand{\green}[1]{{\color{Mygreen}#1}}
\newcommand{\magenta}[1]{{\color{Magenta}#1}}

\newcommand{\darkorange}[1]{{\color{darkorange}#1}}

\newcommand{\violet}[1]{{\color{Violet}#1}}

\newcommand{\mygreen}[1]{{\color{Mygreen}#1}}

\newcommand{\purple}[1]{\textcolor{Purple}{#1}}

\usepackage{ifthen}

\newcommand{\obcolor}[1]{%
\ifthenelse{%
\equal{#1}{9-4-1}\OR\equal{#1}{12-3-1}\OR\equal{#1}{13-3-1}\OR
\equal{#1}{15-2-1}\OR\equal{#1}{16-2-1}\OR\equal{#1}{17-2-1}\OR
\equal{#1}{18-1-7}\OR\equal{#1}{19-1-1}\OR\equal{#1}{20-1-1}\OR
\equal{#1}{21-1-1}
}{\color{ProcessBlue}}{%
\ifthenelse{%
\equal{#1}{10-3-1}\OR\equal{#1}{14-2-1}\OR\equal{#1}{14-2-2}\OR
\equal{#1}{14-2-3}\OR\equal{#1}{18-1-1}\OR\equal{#1}{18-1-2}\OR
\equal{#1}{18-1-3}\OR\equal{#1}{18-1-4}\OR\equal{#1}{18-1-5}\OR
\equal{#1}{18-1-6}\OR\equal{#1}{22-0-1}\OR\equal{#1}{22-0-2}\OR
\equal{#1}{22-0-3}\OR\equal{#1}{22-0-4}\OR\equal{#1}{22-0-5}\OR
\equal{#1}{22-0-6}\OR\equal{#1}{22-0-7}\OR\equal{#1}{22-0-8}\OR
\equal{#1}{22-0-9}\OR\equal{#1}{22-0-10}
}{\color{JungleGreen}}{%
\ifthenelse{%
\equal{#1}{4-3-1}\OR\equal{#1}{8-2-1}\OR\equal{#1}{8-2-2}\OR
\equal{#1}{8-2-3}\OR\equal{#1}{8-2-4}\OR\equal{#1}{9-4-2}\OR
\equal{#1}{11-3-1}\OR\equal{#1}{13-2-1}
}{\color{Salmon}}{%
\ifthenelse{%
\equal{#1}{13-3-2}\OR\equal{#1}{13-3-3}\OR\equal{#1}{13-3-4}\OR
\equal{#1}{13-3-5}\OR\equal{#1}{13-3-6}
}{\color{BurntOrange}}{%
\ifthenelse{%
\equal{#1}{6-4-1}\OR\equal{#1}{8-3-1}\OR\equal{#1}{11-2-1}\OR
\equal{#1}{11-2-2}\OR\equal{#1}{12-4-1}\OR\equal{#1}{14-2-4}\OR
\equal{#1}{14-2-5}\OR\equal{#1}{14-3-2}\OR\equal{#1}{15-1-1}\OR
\equal{#1}{15-1-2}\OR\equal{#1}{15-1-3}
}{\color{Violet}}{%
\ifthenelse{%
\equal{#1}{15-3-2}\OR\equal{#1}{15-3-4}\OR
\equal{#1}{16-3-1}\OR\equal{#1}{17-2-7}\OR\equal{#1}{18-2-1}\OR
\equal{#1}{19-2-1}\OR\equal{#1}{20-2-1}
}{\color{Mahogany}}{%
\color{black!40}%
}}}}}}}

\newcommand{\obpic}[1]{
{\begin{minipage}{3cm}
\begin{center}
{\obcolor{#1} \pwfigh{2.5cm}{#1}}
\vspace{-1mm}

\mbox{\Large
\obcolor{#1}
\StrSubstitute{#1}{-}{.}
}
\end{center}
\end{minipage}
}}

\newcommand{\obspwpw}[1]{{\obcolor{#1}\mbox{\hspace{-0.1mm}$
\raisebox{-2.4ex}{\pwfigh{1cm}{#1}}
$}\hspace{-0.1mm}}}

\newcommand{\pw}{{\mathsf{pw}}}
\providecommand{\cprime}{'}  %

\newcommand{\ds}{\displaystyle}

\title{Structure and Enumeration of Graphs of Pathwidth at Most Two}
\date{}%

\author{Marc Noy\thanks{Departament de Matem\`atiques and Institut de Matem\`atiques (IMTech), Universitat Polit\`ecnica de Catalunya (UPC), Barcelona, Spain. Email: {\tt marc.noy@upc.edu}}\and Juanjo Ru\'e\thanks{Departament de Matemàtiques and Institut de Matemàtiques (IMTech), Universitat Politècnica de Catalunya (UPC), and Centre de Recerca Matemàtica (CRM), Barcelona, Spain. Email: {\tt juan.jose.rue@upc.edu}} \and Dimitrios M. Thilikos\thanks{LIRMM, Univ Montpellier, CNRS, Montpellier, France. Email: \texttt{sedthilk@thilikos.info}}}

\definecolor{ipeblue}{rgb}{0,0,1}
\definecolor{ipebrown}{rgb}{0.647,0.165,0.165}
\definecolor{ipedarkblue}{rgb}{0,0,0.545}
\definecolor{ipedarkcyan}{rgb}{0,0.545,0.545}
\definecolor{ipedarkgray}{gray}{0.66}
\definecolor{ipedarkmagenta}{rgb}{0.545,0,0.545}
\definecolor{ipedarkorange}{rgb}{1,0.549,0}
\definecolor{ipedarkred}{rgb}{0.545,0,0}
\definecolor{ipegold}{rgb}{1,0.843,0}
\definecolor{ipegreen}{rgb}{0,1,0}
\definecolor{ipelightblue}{rgb}{0.678,0.847,0.902}
\definecolor{ipelightgray}{gray}{0.83}
\definecolor{ipelightgreen}{rgb}{0.565,0.933,0.565}
\definecolor{ipeorange}{rgb}{1,0.647,0}
\definecolor{ipepink}{rgb}{1,0.753,0.796}
\definecolor{ipepurple}{rgb}{0.627,0.125,0.941}
\definecolor{ipered}{rgb}{1,0,0}
\definecolor{ipeseagreen}{rgb}{0.18,0.545,0.341}
\definecolor{ipeturquoise}{rgb}{0.251,0.878,0.816}
\definecolor{ipeviolet}{rgb}{0.933,0.51,0.933}
\definecolor{pwLateral}{rgb}{1,0,0}               %
\definecolor{pwPencil}{rgb}{0.76,0.09,0.36}       %
\definecolor{pwPencilFill}{rgb}{1,0.753,0.796}    %
\definecolor{pwCross}{rgb}{0,0.54,0.48}           %
\definecolor{pwCrossFill}{rgb}{0.5,0.8,0.77}      %
\definecolor{pwHoriz}{rgb}{0.5,0,0.5}             %
\definecolor{pwHorizFill}{rgb}{0.78,0.55,0.95}    %
\definecolor{pwZone}{rgb}{0.933,0.51,0.933}       %
\definecolor{pwDoor}{rgb}{0.678,0.847,0.902}      %
\colorlet{pwDoorAny}{pwDoor!45}                   %
\colorlet{pwDoorTrivial}{yellow!45}               %
\definecolor{pwLock}{rgb}{1,0.647,0}              %
\definecolor{pwSeq}{rgb}{0.565,0.933,0.565}       %
\definecolor{pwCat}{rgb}{0.82,0.71,0.55}          %
\definecolor{pwDCat}{rgb}{0.55,0.36,0.26}         %
\colorlet{pwBundle}{black!18}                     %
\colorlet{pwStem}{black!45}                       %
\colorlet{pwBulbBlock}{ipedarkmagenta}            %
\colorlet{pwAttach}{ipeorange}                    %
\colorlet{pwStemPole}{black!55}                   %
\colorlet{pwStemOther}{black!30}                  %
\colorlet{pwFlap}{ipepurple}                      %
\colorlet{pwGadget}{ipeseagreen}                  %
\tikzset{pwv/.style={circle,fill,inner sep=0pt,minimum size=3.6bp},
  pwbase/.style={circle,fill=pwLateral,inner sep=0pt,minimum size=4bp},
  pwpole/.style={circle,draw=black,line width=1.2bp,fill=white,inner sep=0pt,minimum size=4.4bp},
  pwmark/.style={rectangle,draw=black,line width=1.2bp,fill=white,inner sep=0pt,minimum size=4.2bp},
  pwband/.style={line width=9bp,line cap=round,line join=round,opacity=0.75}}
\tikzset{ipe/.style={x=1bp,y=1bp,line width=0.4bp,line cap=butt,line join=round,even odd rule},
  ipel/.style={inner sep=0pt,outer sep=0pt,anchor=base west,font=\normalsize,text=black},
  ipeheavier/.style={line width=0.8bp},ipefat/.style={line width=1.2bp},ipeultrafat/.style={line width=2bp}}
\newcommand{\pwdisks}[3][]{\foreach\pwx/\pwy in{#3}{\node[circle,fill,inner sep=0pt,minimum size=2*#2bp,#1] at (\pwx,\pwy) {};}}
\makeatletter
\newcommand{\pwdeffig}[2]{\@namedef{pwfig@#1}{\begin{tikzpicture}[ipe]#2\end{tikzpicture}}}
\newcommand{\pwfig}[1]{\@ifundefined{pwfig@#1}{\PackageError{pw2count}{Figure #1 is not defined}{}}{\@nameuse{pwfig@#1}}}
\makeatother
\newcommand{\pwfigh}[2]{\resizebox{!}{#1}{\pwfig{#2}}}
\newcommand{\pwpoles}[2][]{\foreach\pwx/\pwy in{#2}{\node[pwpole,#1] at (\pwx,\pwy) {};}}
\newcommand{\casefig}[1]{\par{\centering\tikzset{ipel/.append style={font=\small}}#1\par}\noindent\ignorespaces}
\newcommand{\pwfigw}[2]{\resizebox{#1}{!}{\pwfig{#2}}}
\newcommand{\pwfigs}[2]{{\tikzset{every picture/.append style={scale=#1}}\pwfig{#2}}}
\newcommand{\bulbfigscale}{0.75}
\newcommand{\pwcasescale}{1.1}  %

\pwdeffig{4-3-1}{%
\useasboundingbox (0,0) rectangle (57.2,65.2);
\pwdisks{3}{48.6/16.6}
\draw[ipefat] (48.6,16.6)--(8.6,16.6);
\draw[ipefat] (8.6,16.6)--(28.6,48.6)--(48.6,16.6);
\pwdisks{3}{28.6/48.6,8.6/16.6,28.6/28.6}
\draw[ipefat] (28.6,48.6)--(28.6,28.6);
\draw[ipefat] (28.6,28.6)--(8.6,16.6);
\draw[ipefat] (28.6,28.6)--(48.6,16.6);
\path[draw=white,ipefat] (0.6,64.6)--(0.6,0.6)--(56.6,0.6)--(56.6,64.6)--cycle;}
\pwdeffig{6-4-1}{%
\useasboundingbox (0,0) rectangle (65.2,65.2);
\draw[ipefat] (8.6,16.6)--(56.6,16.6);
\draw[ipefat] (8.6,16.6)--(32.6,48.6)--(56.6,16.6);
\draw[ipefat] (20.6,32.6)--(44.6,32.6);
\draw[ipefat] (44.6,32.6)--(32.6,16.6);
\draw[ipefat] (32.6,16.6)--(20.6,32.6);
\pwdisks{3}{32.6/48.6,20.6/32.6,8.6/16.6,32.6/16.6,56.6/16.6,44.6/32.6}
\path[draw=white,ipefat] (0.6,64.6)--(0.6,0.6)--(64.6,0.6)--(64.6,64.6)--cycle;}
\pwdeffig{8-2-1}{%
\useasboundingbox (0,0) rectangle (65.2,65.2);
\draw[ipefat] (8.6,32.6)--(24.6,48.6)--(40.6,48.6)--(56.6,32.6)--(40.6,16.6)--(24.6,16.6)--(8.6,32.6);
\draw[ipefat] (8.6,32.6)--(24.6,32.6)--(40.6,32.6)--(56.6,32.6);
\pwdisks{3}{8.6/32.6,24.6/48.6,40.6/48.6,24.6/32.6,40.6/32.6,56.6/32.6,40.6/16.6,24.6/16.6}
\path[draw=white,ipefat] (0.6,64.6)--(0.6,0.6)--(64.6,0.6)--(64.6,64.6)--cycle;}
\pwdeffig{8-2-2}{%
\useasboundingbox (0,0) rectangle (65.2,65.2);
\draw[ipefat] (8.6,32.6)--(24.6,48.6)--(40.6,48.6)--(56.6,32.6)--(40.6,16.6)--(24.6,16.6)--(8.6,32.6);
\draw[ipefat] (8.6,32.6)--(24.6,32.6)--(40.6,32.6)--(56.6,32.6);
\pwdisks{3}{8.6/32.6,24.6/48.6,40.6/48.6,56.6/32.6,40.6/16.6,24.6/16.6,32.6/32.6,32.6/32.6}
\draw[ipefat] (32.6,32.6)--(32.6,24.6);
\pwdisks{3}{32.6/24.6}
\path[draw=white,ipefat] (0.6,64.6)--(0.6,0.6)--(64.6,0.6)--(64.6,64.6)--cycle;}
\pwdeffig{8-2-3}{%
\useasboundingbox (0,0) rectangle (65.2,65.2);
\draw[ipefat] (8.6,32.6)--(32.6,48.6)--(56.6,32.6)--(32.6,16.6)--(8.6,32.6);
\draw[ipefat] (32.6,48.6)--(32.6,60.6);
\draw[ipefat] (32.6,16.6)--(32.6,4.6);
\pwdisks{3}{8.6/32.6,32.6/48.6,32.6/60.6,56.6/32.6,32.6/16.6,32.6/4.6}
\draw[ipefat] (8.6,32.6)--(56.6,32.6);
\pwdisks{3}{24.6/32.6,40.6/32.6}
\path[draw=white,ipefat] (0.6,64.6)--(0.6,0.6)--(64.6,0.6)--(64.6,64.6)--cycle;}
\pwdeffig{8-2-4}{%
\useasboundingbox (0,0) rectangle (65.2,65.2);
\draw[ipefat] (8.6,32.6)--(32.6,48.6)--(56.6,32.6)--(32.6,16.6)--(8.6,32.6);
\draw[ipefat] (32.6,48.6)--(32.6,60.6);
\draw[ipefat] (32.6,16.6)--(32.6,4.6);
\pwdisks{3}{8.6/32.6,32.6/48.6,32.6/60.6,56.6/32.6,32.6/16.6,32.6/4.6}
\draw[ipefat] (8.6,32.6)--(56.6,32.6);
\pwdisks{3}{32.6/32.6}
\draw[ipefat] (32.6,32.6)--(32.6,24.6);
\pwdisks{3}{32.6/24.6}
\path[draw=white,ipefat] (0.6,64.6)--(0.6,0.6)--(64.6,0.6)--(64.6,64.6)--cycle;}
\pwdeffig{8-3-1}{%
\useasboundingbox (0,0) rectangle (65.2,65.2);
\draw[ipefat] (16.6,8.6)--(32.6,32.6)--(48.6,8.6)--(16.6,8.6);
\draw[ipefat] (24.6,20.6)--(32.6,8.6)--(40.6,20.6);
\draw[ipefat] (32.6,32.6)--(32.6,56.6);
\pwdisks{3}{32.6/32.6,32.6/56.6,32.6/44.6,24.6/20.6,32.6/8.6,40.6/20.6,48.6/8.6,16.6/8.6}
\path[draw=white,ipefat] (8.6,0.6)--(8.6,64.6)--(56.6,64.6)--(56.6,0.6)--cycle;
\path[draw=white,ipefat] (0.6,64.6)--(0.6,0.6)--(64.6,0.6)--(64.6,64.6)--cycle;}
\pwdeffig{9-4-1}{%
\useasboundingbox (0,0) rectangle (65.2,65.2);
\draw[ipefat] (24.6,28.6)--(32.6,40.6)--(40.6,28.6)--cycle;
\draw[ipefat] (32.6,40.6)--(24.6,52.6)--(40.6,52.6)--cycle;
\draw[ipefat] (40.6,28.6)--(56.6,28.6)--(48.6,16.6)--cycle;
\draw[ipefat] (24.6,28.6)--(16.6,16.6)--(8.6,28.6)--(24.6,28.6);
\pwdisks{3}{24.6/52.6,40.6/52.6,32.6/40.6,40.6/28.6,56.6/28.6,48.6/16.6,24.6/28.6,8.6/28.6,16.6/16.6}
\path[draw=white,ipefat] (0.6,64.6)--(0.6,0.6)--(64.6,0.6)--(64.6,64.6)--cycle;}
\pwdeffig{9-4-2}{%
\useasboundingbox (0,0) rectangle (65.2,65.2);
\draw[ipefat] (8.6,32.6)--(20.6,40.6)--(20.6,24.6)--(8.6,32.6);
\draw[ipefat] (20.6,40.6)--(32.6,40.6)--(36.6,40.6)--(36.6,24.6)--(20.6,24.6);
\draw[ipefat] (36.6,40.6)--(48.6,56.6)--(56.6,40.6)--(36.6,40.6);
\draw[ipefat] (36.6,24.6)--(56.6,24.6)--(48.6,8.6)--(36.6,24.6);
\pwdisks{3}{20.6/40.6,20.6/24.6,36.6/24.6,48.6/56.6,56.6/24.6,48.6/8.6,56.6/40.6,36.6/40.6,8.6/32.6}
\path[draw=white,ipefat] (0.6,64.6)--(0.6,0.6)--(64.6,0.6)--(64.6,64.6)--cycle;}
\pwdeffig{10-3-1}{%
\useasboundingbox (0,0) rectangle (65.2,65.2);
\draw[ipefat] (8.6,44.6)--(20.6,56.6)--(24.6,40.6)--(8.6,44.6);
\draw[ipefat] (40.6,40.6)--(44.6,56.6)--(56.6,44.6)--(40.6,40.6);
\draw[ipefat] (32.6,24.6)--(24.6,8.6)--(40.6,8.6)--(32.6,24.6);
\draw[ipefat] (24.6,40.6)--(32.6,32.6)--(40.6,40.6);
\draw[ipefat] (32.6,32.6)--(32.6,24.6);
\pwdisks{3}{20.6/56.6,44.6/56.6,56.6/44.6,40.6/40.6,24.6/40.6,8.6/44.6,32.6/32.6,32.6/24.6,24.6/8.6,40.6/8.6}
\path[draw=white,ipefat] (0.6,64.6)--(0.6,0.6)--(64.6,0.6)--(64.6,64.6)--cycle;}
\pwdeffig{11-2-1}{%
\useasboundingbox (0,0) rectangle (61.2,65.2);
\draw[ipefat] (36.6,48.6)--(52.6,56.6);
\draw[ipefat] (36.6,16.6)--(52.6,8.6);
\draw[ipefat] (44.6,32.6)--(52.6,32.6);
\pwdisks{3}{52.6/56.6,52.6/32.6,44.6/32.6,36.6/48.6,36.6/16.6,52.6/8.6}
\draw[ipefat] (8.6,32.6)--(20.6,40.6)--(20.6,28.6)--(20.6,24.6)--(8.6,32.6);
\pwdisks{3}{8.6/32.6}
\draw[ipefat] (20.6,40.6)--(36.6,48.6)--(44.6,32.6)--(36.6,16.6);
\draw[ipefat] (20.6,24.6)--(36.6,16.6);
\pwdisks{3}{20.6/40.6,20.6/24.6}
\path[draw=white,ipefat] (0.6,64.6)--(0.6,0.6)--(60.6,0.6)--(60.6,64.6)--cycle;
\pwdisks{3}{44.6/52.6,44.6/12.6}}
\pwdeffig{11-2-2}{%
\useasboundingbox (0,0) rectangle (57.2,65.2);
\draw[ipefat] (8.6,32.6)--(20.6,40.6)--(20.6,28.6)--(20.6,24.6)--(8.6,32.6);
\draw[ipefat] (32.6,48.6)--(48.6,56.6);
\draw[ipefat] (32.6,16.6)--(48.6,8.6);
\pwdisks{3}{48.6/56.6,32.6/48.6,20.6/40.6,20.6/24.6,8.6/32.6,32.6/16.6,48.6/8.6}
\draw[ipefat] (32.6,48.6)--(20.6,40.6);
\draw[ipefat] (20.6,24.6)--(32.6,16.6);
\draw[ipefat] (32.6,48.6)--(44.6,40.6)--(44.6,24.6)--(32.6,16.6);
\pwdisks{3}{44.6/40.6,44.6/24.6}
\path[draw=white,ipefat] (0.6,64.6)--(0.6,0.6)--(56.6,0.6)--(56.6,64.6)--cycle;
\pwdisks{3}{40.6/52.6,40.6/12.6}}
\pwdeffig{11-3-1}{%
\useasboundingbox (0,0) rectangle (69.2,65.2);
\draw[ipefat] (8.6,32.6)--(20.6,40.6)--(20.6,24.6)--(8.6,32.6);
\draw[ipefat] (20.6,40.6)--(32.6,40.6)--(36.6,40.6)--(36.6,24.6)--(20.6,24.6);
\draw[ipefat] (36.6,24.6)--(56.6,24.6)--(48.6,8.6)--(36.6,24.6);
\pwdisks{3}{20.6/40.6,20.6/24.6,36.6/24.6,56.6/24.6,48.6/8.6,36.6/40.6,8.6/32.6}
\draw[ipefat] (36.6,40.6)--(60.6,40.6);
\draw[ipefat] (36.6,40.6)--(52.6,56.6);
\pwdisks{3}{44.6/48.6,52.6/56.6,48.6/40.6,60.6/40.6}
\path[draw=white,ipefat] (0.6,64.6)--(0.6,0.6)--(68.6,0.6)--(68.6,64.6)--cycle;}
\pwdeffig{12-3-1}{%
\useasboundingbox (0,0) rectangle (65.2,65.2);
\draw[ipefat] (24.6,40.6)--(40.6,40.6);
\path[draw=white,ipefat] (0.6,64.6)--(0.6,0.6)--(64.6,0.6)--(64.6,64.6)--cycle;
\draw[ipefat] (8.6,44.6)--(20.6,56.6)--(24.6,40.6)--(8.6,44.6);
\draw[ipefat] (40.6,40.6)--(44.6,56.6)--(56.6,44.6)--(40.6,40.6);
\pwdisks{3}{20.6/56.6,44.6/56.6,56.6/44.6,40.6/40.6,24.6/40.6,8.6/44.6}
\draw[ipefat] (32.6,16.6)--(56.6,8.6);
\draw[ipefat] (32.6,16.6)--(8.6,8.6);
\pwdisks{3}{32.6/16.6,44.6/12.6,56.6/8.6,20.6/12.6,8.6/8.6}
\draw[ipefat] (24.6,40.6)--(32.6,28.6)--(40.6,40.6);
\draw[ipefat] (32.6,28.6)--(32.6,16.6);
\pwdisks{3}{32.6/28.6}}
\pwdeffig{12-4-1}{%
\useasboundingbox (0,0) rectangle (57.2,65.2);
\pwdisks{3}{12.6/52.6}
\draw[ipefat] (8.6,32.6)--(20.6,40.6)--(20.6,24.6)--(8.6,32.6);
\draw[ipefat] (20.6,40.6)--(32.6,32.6)--(20.6,24.6);
\draw[ipefat] (20.6,40.6)--(12.6,52.6)--(28.6,52.6)--(20.6,40.6);
\draw[ipefat] (20.6,24.6)--(12.6,12.6)--(28.6,12.6)--(20.6,24.6);
\pwdisks{3}{28.6/52.6,32.6/32.6,20.6/40.6,8.6/32.6,20.6/24.6,12.6/12.6,28.6/12.6}
\draw[ipefat] (32.6,32.6)--(48.6,48.6);
\draw[ipefat] (32.6,32.6)--(48.6,16.6);
\pwdisks{3}{40.6/40.6,48.6/48.6,48.6/16.6,40.6/24.6}
\path[draw=white,ipefat] (0.6,64.6)--(0.6,0.6)--(56.6,0.6)--(56.6,64.6)--cycle;}
\pwdeffig{13-2-1}{%
\useasboundingbox (0,0) rectangle (69.2,65.2);
\draw[ipefat] (8.6,32.6)--(20.6,40.6)--(20.6,24.6)--(8.6,32.6);
\draw[ipefat] (20.6,40.6)--(32.6,40.6)--(36.6,40.6)--(36.6,24.6)--(20.6,24.6);
\pwdisks{3}{20.6/40.6,20.6/24.6,36.6/24.6,36.6/40.6,8.6/32.6}
\draw[ipefat] (36.6,40.6)--(60.6,40.6);
\draw[ipefat] (36.6,40.6)--(52.6,56.6);
\pwdisks{3}{44.6/48.6,52.6/56.6,48.6/40.6,60.6/40.6}
\draw[ipefat] (20.6,40.6)--(32.6,40.6)--(36.6,40.6)--(36.6,24.6)--(20.6,24.6);
\pwdisks{3}{36.6/40.6}
\draw[ipefat] (36.6,40.6)--(60.6,40.6);
\draw[ipefat] (36.6,40.6)--(52.6,56.6);
\pwdisks{3}{48.6/40.6,60.6/40.6,48.6/24.6,60.6/24.6,48.6/24.6,60.6/24.6}
\draw[ipefat] (36.6,24.6)--(60.6,24.6);
\draw[ipefat] (36.6,24.6)--(52.6,8.6);
\pwdisks{3}{44.6/16.6,44.6/16.6,52.6/8.6,52.6/8.6}
\path[draw=white,ipefat] (0.6,64.6)--(0.6,0.6)--(68.6,0.6)--(68.6,64.6)--cycle;}
\pwdeffig{13-3-1}{%
\useasboundingbox (0,0) rectangle (65.2,65.2);
\draw[ipefat] (24.6,24.6)--(32.6,36.6)--(40.6,24.6)--cycle;
\draw[ipefat] (40.6,24.6)--(56.6,24.6)--(48.6,12.6)--cycle;
\draw[ipefat] (24.6,24.6)--(16.6,12.6)--(8.6,24.6)--(24.6,24.6);
\pwdisks{3}{32.6/36.6,40.6/24.6,56.6/24.6,48.6/12.6,24.6/24.6,8.6/24.6,16.6/12.6}
\draw[ipefat] (32.6,36.6)--(16.6,52.6);
\draw[ipefat] (32.6,36.6)--(32.6,52.6);
\draw[ipefat] (32.6,36.6)--(48.6,52.6);
\pwdisks{3}{40.6/44.6,48.6/52.6,32.6/52.6,32.6/44.6,16.6/52.6,24.6/44.6}
\path[draw=white,ipefat] (0.6,64.6)--(0.6,0.6)--(64.6,0.6)--(64.6,64.6)--cycle;}
\pwdeffig{13-3-2}{%
\useasboundingbox (0,0) rectangle (65.2,65.2);
\pwdisks{3}{8.6/32.6}
\draw[ipefat] (8.6,32.6)--(24.6,32.6);
\pwdisks{3}{16.6/32.6,24.6/32.6}
\draw[ipefat] (24.6,32.6)--(32.6,44.6);
\draw[ipefat] (24.6,32.6)--(32.6,20.6);
\draw[ipefat] (32.6,44.6)--(44.6,36.6);
\draw[ipefat] (32.6,20.6)--(44.6,28.6);
\draw[ipefat] (44.6,28.6)--(44.6,36.6);
\pwdisks{3}{32.6/44.6,32.6/20.6,44.6/36.6,44.6/28.6}
\draw[ipefat] (44.6,36.6)--(56.6,40.6)--(48.6,48.6)--(44.6,36.6);
\draw[ipefat] (44.6,28.6)--(56.6,24.6)--(48.6,16.6)--(44.6,28.6);
\pwdisks{3}{48.6/48.6,56.6/40.6,56.6/24.6,48.6/16.6}
\draw[ipefat] (32.6,44.6)--(24.6,52.6);
\draw[ipefat] (32.6,20.6)--(24.6,12.6);
\pwdisks{3}{24.6/52.6,24.6/12.6}
\path[draw=white,ipefat] (0.6,64.6)--(0.6,0.6)--(64.6,0.6)--(64.6,64.6)--cycle;}
\pwdeffig{13-3-3}{%
\useasboundingbox (0,0) rectangle (61.2,69.2);
\path[draw=white,ipefat] (0.6,64.6)--(0.6,0.6)--(60.6,0.6)--(60.6,64.6)--cycle;
\path[draw=white,ipefat] (0.6,68.6)--(0.6,4.6)--(60.6,4.6)--(60.6,68.6)--cycle;
\draw[ipefat] (40.6,36.6)--(44.6,48.6)--(52.6,40.6)--(40.6,36.6);
\draw[ipefat] (28.6,44.6)--(28.6,52.6);
\draw[ipefat] (16.6,36.6)--(8.6,52.6);
\pwdisks{3}{8.6/52.6,12.6/44.6,16.6/36.6,28.6/44.6,28.6/52.6,44.6/48.6,52.6/40.6}
\draw[ipefat] (16.6,36.6)--(28.6,44.6)--(40.6,36.6)--(40.6,24.6)--(28.6,16.6)--(16.6,24.6)--(16.6,36.6);
\pwdisks{3}{16.6/24.6,28.6/16.6}
\draw[ipefat] (40.6,24.6)--(52.6,20.6)--(44.6,12.6)--(40.6,24.6);
\pwdisks{3}{40.6/24.6,52.6/20.6,44.6/12.6,40.6/36.6}}
\pwdeffig{13-3-4}{%
\useasboundingbox (0,0) rectangle (73.2,65.2);
\draw[ipefat] (24.6,32.6)--(32.6,44.6)--(44.6,48.6);
\draw[ipefat] (24.6,32.6)--(32.6,20.6)--(44.6,16.6);
\draw[ipefat] (44.6,16.6)--(52.6,28.6)--(52.6,36.6);
\draw[ipefat] (44.6,48.6)--(52.6,36.6);
\draw[ipefat] (52.6,36.6)--(56.6,48.6)--(64.6,40.6);
\draw[ipefat] (64.6,40.6)--(52.6,36.6);
\draw[ipefat] (52.6,28.6)--(64.6,24.6)--(56.6,16.6)--(52.6,28.6);
\pwdisks{3}{32.6/44.6,44.6/48.6,52.6/36.6,56.6/48.6,64.6/40.6,64.6/24.6,52.6/28.6,32.6/20.6,44.6/16.6,56.6/16.6,24.6/32.6}
\draw[ipefat] (24.6,32.6)--(16.6,32.6);
\draw[ipefat] (16.6,32.6)--(8.6,32.6);
\pwdisks{3}{16.6/32.6,8.6/32.6}
\path[draw=white,ipefat] (0.6,64.6)--(0.6,0.6)--(72.6,0.6)--(72.6,64.6)--cycle;}
\pwdeffig{13-3-5}{%
\useasboundingbox (0,0) rectangle (53.2,65.2);
\draw[ipefat] (16.6,44.6)--(16.6,28.6)--(32.6,28.6)--(32.6,44.6)--cycle;
\draw[ipefat] (32.6,44.6)--(36.6,56.6)--(44.6,48.6)--(32.6,44.6);
\draw[ipefat] (32.6,28.6)--(36.6,16.6)--(44.6,24.6)--(32.6,28.6);
\pwdisks{3}{16.6/44.6,16.6/28.6,32.6/44.6,36.6/56.6,44.6/48.6,44.6/24.6,36.6/16.6,32.6/28.6}
\draw[ipefat] (16.6,28.6)--(24.6,12.6);
\draw[ipefat] (16.6,28.6)--(8.6,12.6);
\pwdisks{3}{20.6/20.6,24.6/12.6,12.6/20.6,8.6/12.6}
\draw[ipefat] (16.6,44.6)--(8.6,52.6);
\pwdisks{3}{8.6/52.6}
\path[draw=white,ipefat] (0.6,64.6)--(0.6,0.6)--(52.6,0.6)--(52.6,64.6)--cycle;}
\pwdeffig{13-3-6}{%
\useasboundingbox (0,0) rectangle (57.2,65.2);
\draw[ipefat] (24.6,44.6)--(36.6,36.6);
\draw[ipefat] (24.6,20.6)--(36.6,28.6);
\draw[ipefat] (36.6,28.6)--(36.6,36.6);
\pwdisks{3}{24.6/44.6,24.6/20.6,36.6/36.6,36.6/28.6}
\draw[ipefat] (36.6,36.6)--(48.6,40.6)--(40.6,48.6)--(36.6,36.6);
\draw[ipefat] (36.6,28.6)--(48.6,24.6)--(40.6,16.6)--(36.6,28.6);
\pwdisks{3}{40.6/48.6,48.6/40.6,48.6/24.6,40.6/16.6}
\draw[ipefat] (24.6,20.6)--(16.6,4.6);
\draw[ipefat] (24.6,20.6)--(8.6,12.6);
\pwdisks{3}{16.6/16.6,8.6/12.6,16.6/4.6,20.6/12.6}
\draw[ipefat] (24.6,44.6)--(12.6,32.6)--(24.6,20.6);
\pwdisks{3}{12.6/32.6}
\path[draw=white,ipefat] (0.6,0.6)--(0.6,64.6)--(56.6,64.6)--(56.6,0.6)--cycle;}
\pwdeffig{13-3-7}{%
\useasboundingbox (0,0) rectangle (57.2,65.2);
\draw[ipefat] (28.6,28.6)--(28.6,12.6);
\pwdisks{3}{28.6/28.6,16.6/28.6,28.6/20.6,28.6/12.6,40.6/28.6}
\draw[ipefat] (36.6,40.6)--(44.6,56.6);
\draw[ipefat] (20.6,40.6)--(12.6,56.6);
\pwdisks{3}{20.6/40.6,16.6/48.6,12.6/56.6,44.6/56.6,40.6/48.6,36.6/40.6}
\draw[ipefat] (20.6,40.6)--(16.6,28.6)--(28.6,28.6)--(20.6,40.6)--(36.6,40.6)--(28.6,28.6)--(40.6,28.6)--(36.6,40.6);
\draw[ipefat] (16.6,28.6)--(8.6,20.6);
\pwdisks{3}{8.6/20.6}
\draw[ipefat] (40.6,28.6)--(48.6,20.6);
\pwdisks{3}{48.6/20.6}
\path[draw=white,ipefat] (0.6,64.6)--(0.6,0.6)--(56.6,0.6)--(56.6,64.6)--cycle;}
\pwdeffig{13-3-8}{%
\useasboundingbox (0,0) rectangle (57.2,65.2);
\draw[ipefat] (28.6,28.6)--(28.6,12.6);
\pwdisks{3}{28.6/28.6,28.6/20.6,28.6/12.6,40.6/28.6}
\draw[ipefat] (40.6,28.6)--(28.6,28.6);
\draw[ipefat] (36.6,40.6)--(44.6,56.6);
\draw[ipefat] (20.6,40.6)--(12.6,56.6);
\pwdisks{3}{20.6/40.6,16.6/48.6,12.6/56.6,44.6/56.6,40.6/48.6,36.6/40.6}
\draw[ipefat] (20.6,40.6)--(28.6,28.6)--(36.6,40.6)--(40.6,28.6);
\draw[ipefat] (36.6,40.6)--(20.6,40.6);
\draw[ipefat] (28.6,28.6)--(16.6,20.6)--(8.6,32.6)--(20.6,40.6);
\pwdisks{3}{8.6/32.6,16.6/20.6}
\draw[ipefat] (40.6,28.6)--(48.6,20.6);
\pwdisks{3}{48.6/20.6}
\path[draw=white,ipefat] (0.6,64.6)--(0.6,0.6)--(56.6,0.6)--(56.6,64.6)--cycle;}
\pwdeffig{13-3-9}{%
\useasboundingbox (0,0) rectangle (57.2,65.2);
\draw[ipefat] (28.6,28.6)--(28.6,12.6);
\pwdisks{3}{28.6/28.6,28.6/20.6,28.6/12.6}
\draw[ipefat] (36.6,40.6)--(44.6,56.6);
\draw[ipefat] (20.6,40.6)--(12.6,56.6);
\pwdisks{3}{20.6/40.6,16.6/48.6,12.6/56.6,44.6/56.6,40.6/48.6,36.6/40.6}
\draw[ipefat] (36.6,40.6)--(20.6,40.6);
\draw[ipefat] (28.6,28.6)--(16.6,20.6)--(8.6,32.6)--(20.6,40.6);
\pwdisks{3}{8.6/32.6,16.6/20.6}
\draw[ipefat] (20.6,40.6)--(28.6,28.6);
\draw[ipefat] (28.6,28.6)--(36.6,40.6);
\draw[ipefat] (36.6,40.6)--(48.6,32.6)--(40.6,20.6)--(28.6,28.6);
\pwdisks{3}{48.6/32.6,40.6/20.6}
\path[draw=white,ipefat] (0.6,64.6)--(0.6,0.6)--(56.6,0.6)--(56.6,64.6)--cycle;}
\pwdeffig{14-2-1}{%
\useasboundingbox (0,0) rectangle (65.2,65.2);
\pwdisks{3}{24.6/16.6}
\draw[ipefat] (8.6,44.6)--(20.6,56.6)--(24.6,40.6)--(8.6,44.6);
\draw[ipefat] (40.6,40.6)--(44.6,56.6)--(56.6,44.6)--(40.6,40.6);
\draw[ipefat] (24.6,40.6)--(32.6,32.6)--(40.6,40.6);
\draw[ipefat] (32.6,32.6)--(32.6,24.6);
\pwdisks{3}{20.6/56.6,44.6/56.6,56.6/44.6,40.6/40.6,24.6/40.6,8.6/44.6,32.6/32.6,32.6/24.6}
\draw[ipefat] (32.6,24.6)--(32.6,8.6);
\pwdisks{3}{32.6/16.6}
\draw[ipefat] (32.6,24.6)--(48.6,8.6);
\draw[ipefat] (32.6,24.6)--(16.6,8.6);
\pwdisks{3}{16.6/8.6,32.6/8.6,40.6/16.6,48.6/8.6}
\path[draw=white,ipefat] (0.6,64.6)--(0.6,0.6)--(64.6,0.6)--(64.6,64.6)--cycle;}
\pwdeffig{14-2-2}{%
\useasboundingbox (0,0) rectangle (65.2,65.2);
\pwdisks{3}{40.6/8.6}
\draw[ipefat] (8.6,48.6)--(20.6,60.6)--(24.6,44.6)--(8.6,48.6);
\draw[ipefat] (40.6,44.6)--(44.6,60.6)--(56.6,48.6)--(40.6,44.6);
\draw[ipefat] (24.6,44.6)--(32.6,36.6)--(40.6,44.6);
\draw[ipefat] (32.6,36.6)--(32.6,28.6);
\pwdisks{3}{20.6/60.6,44.6/60.6,56.6/48.6,40.6/44.6,24.6/44.6,8.6/48.6,32.6/36.6,32.6/28.6}
\draw[ipefat] (32.6,28.6)--(32.6,12.6);
\pwdisks{3}{32.6/20.6,32.6/12.6}
\draw[ipefat] (32.6,12.6)--(48.6,4.6);
\draw[ipefat] (32.6,12.6)--(16.6,4.6);
\pwdisks{3}{48.6/4.6,24.6/8.6,16.6/4.6}
\path[draw=white,ipefat] (0.6,64.6)--(0.6,0.6)--(64.6,0.6)--(64.6,64.6)--cycle;}
\pwdeffig{14-2-3}{%
\useasboundingbox (0,0) rectangle (65.2,65.2);
\draw[ipefat] (8.6,48.6)--(20.6,60.6)--(24.6,44.6)--(8.6,48.6);
\draw[ipefat] (40.6,44.6)--(44.6,60.6)--(56.6,48.6)--(40.6,44.6);
\draw[ipefat] (24.6,44.6)--(32.6,36.6)--(40.6,44.6);
\draw[ipefat] (32.6,36.6)--(32.6,28.6);
\pwdisks{3}{20.6/60.6,44.6/60.6,56.6/48.6,40.6/44.6,24.6/44.6,8.6/48.6,32.6/36.6,32.6/28.6,32.6/20.6}
\draw[ipefat] (32.6,28.6)--(32.6,20.6);
\draw[ipefat] (32.6,28.6)--(40.6,28.6);
\draw[ipefat] (32.6,20.6)--(40.6,12.6);
\draw[ipefat] (32.6,20.6)--(24.6,12.6);
\draw[ipefat] (40.6,12.6)--(48.6,4.6);
\draw[ipefat] (24.6,12.6)--(16.6,4.6);
\pwdisks{3}{48.6/4.6,40.6/12.6,24.6/12.6,16.6/4.6}
\draw[ipefat] (40.6,28.6)--(44.6,28.6);
\pwdisks{3}{44.6/28.6}
\path[draw=white,ipefat] (0.6,64.6)--(0.6,0.6)--(64.6,0.6)--(64.6,64.6)--cycle;}
\pwdeffig{14-2-4}{%
\useasboundingbox (0,0) rectangle (57.2,65.2);
\draw[ipefat] (16.6,40.6)--(8.6,48.6);
\draw[ipefat] (16.6,40.6)--(40.6,40.6);
\draw[ipefat] (40.6,40.6)--(48.6,48.6);
\draw[ipefat] (28.6,40.6)--(28.6,56.6);
\pwdisks{3}{28.6/40.6,16.6/40.6,8.6/48.6,28.6/56.6,28.6/48.6,48.6/48.6,40.6/40.6}
\draw[ipefat] (16.6,40.6)--(16.6,24.6);
\draw[ipefat] (40.6,40.6)--(40.6,24.6);
\draw[ipefat] (16.6,24.6)--(40.6,24.6);
\draw[ipefat] (40.6,24.6)--(48.6,8.6);
\draw[ipefat] (16.6,24.6)--(8.6,8.6);
\pwdisks{3}{40.6/24.6,44.6/16.6,48.6/8.6,16.6/24.6,12.6/16.6,8.6/8.6}
\draw[ipefat] (28.6,40.6)--(28.6,24.6);
\pwdisks{3}{28.6/24.6}
\path[draw=white,ipefat] (0.6,64.6)--(0.6,0.6)--(56.6,0.6)--(56.6,64.6)--cycle;}
\pwdeffig{14-2-5}{%
\useasboundingbox (0,0) rectangle (65.2,65.2);
\draw[ipefat] (8.6,8.6)--(16.6,24.6);
\draw[ipefat] (16.6,24.6)--(16.6,40.6)--(32.6,40.6)--(32.6,24.6)--(16.6,24.6);
\draw[ipefat] (32.6,40.6)--(44.6,44.6)--(56.6,32.6)--(44.6,20.6)--(32.6,24.6);
\draw[ipefat] (16.6,40.6)--(8.6,48.6);
\draw[ipefat] (32.6,40.6)--(32.6,56.6);
\pwdisks{3}{32.6/40.6,16.6/40.6,16.6/24.6,8.6/48.6,12.6/16.6,8.6/8.6,32.6/24.6,44.6/44.6,56.6/32.6,44.6/20.6}
\draw[ipefat] (44.6,20.6)--(52.6,4.6);
\pwdisks{3}{48.6/12.6,52.6/4.6,32.6/56.6,32.6/48.6}
\path[draw=white,ipefat] (0.6,64.6)--(0.6,0.6)--(64.6,0.6)--(64.6,64.6)--cycle;}
\pwdeffig{14-2-6}{%
\useasboundingbox (0,0) rectangle (65.2,65.2);
\draw[ipefat] (32.6,40.6)--(44.6,44.6)--(56.6,32.6)--(44.6,20.6)--(32.6,24.6);
\draw[ipefat] (32.6,40.6)--(32.6,56.6);
\pwdisks{3}{32.6/40.6,32.6/24.6,44.6/44.6,56.6/32.6,44.6/20.6}
\draw[ipefat] (44.6,20.6)--(52.6,4.6);
\pwdisks{3}{48.6/12.6,52.6/4.6,32.6/56.6,32.6/48.6}
\draw[ipefat] (32.6,40.6)--(20.6,44.6);
\draw[ipefat] (20.6,44.6)--(8.6,32.6)--(20.6,20.6)--(32.6,24.6);
\draw[ipefat] (20.6,20.6)--(16.6,12.6)--(12.6,4.6);
\pwdisks{3}{20.6/44.6,8.6/32.6,20.6/20.6,16.6/12.6,12.6/4.6}
\draw[ipefat] (32.6,40.6)--(32.6,24.6);
\path[draw=white,ipefat] (0.6,64.6)--(0.6,0.6)--(64.6,0.6)--(64.6,64.6)--cycle;}
\pwdeffig{14-2-7}{%
\useasboundingbox (0,0) rectangle (61.2,65.2);
\draw[ipefat] (28.6,40.6)--(28.6,24.6)--(44.6,24.6)--(44.6,40.6)--cycle;
\draw[ipefat] (28.6,40.6)--(16.6,32.6)--(28.6,24.6);
\draw[ipefat] (28.6,40.6)--(28.6,56.6);
\draw[ipefat] (28.6,24.6)--(28.6,8.6);
\draw[ipefat] (44.6,40.6)--(52.6,56.6);
\draw[ipefat] (44.6,24.6)--(52.6,8.6);
\pwdisks{3}{28.6/40.6,28.6/48.6,28.6/56.6,28.6/24.6,28.6/16.6,28.6/8.6,44.6/40.6,52.6/56.6,48.6/48.6,44.6/24.6,48.6/16.6,52.6/8.6}
\draw[ipefat] (16.6,32.6)--(8.6,32.6);
\pwdisks{3}{16.6/32.6,8.6/32.6}
\path[draw=white,ipefat] (0.6,64.6)--(0.6,0.6)--(60.6,0.6)--(60.6,64.6)--cycle;}
\pwdeffig{14-2-8}{%
\useasboundingbox (0,0) rectangle (57.2,65.2);
\draw[ipefat] (24.6,40.6)--(24.6,24.6)--(40.6,24.6)--(40.6,40.6)--cycle;
\draw[ipefat] (24.6,40.6)--(24.6,56.6);
\draw[ipefat] (24.6,24.6)--(24.6,8.6);
\draw[ipefat] (40.6,40.6)--(48.6,56.6);
\draw[ipefat] (40.6,24.6)--(48.6,8.6);
\pwdisks{3}{24.6/40.6,24.6/48.6,24.6/56.6,24.6/24.6,24.6/16.6,24.6/8.6,40.6/40.6,48.6/56.6,44.6/48.6,40.6/24.6,44.6/16.6,48.6/8.6}
\draw[ipefat] (8.6,40.6)--(8.6,24.6)--(24.6,24.6)--(24.6,40.6)--cycle;
\pwdisks{3}{8.6/40.6,8.6/24.6}
\path[draw=white,ipefat] (0.6,64.6)--(0.6,0.6)--(56.6,0.6)--(56.6,64.6)--cycle;}
\pwdeffig{14-3-1}{%
\useasboundingbox (0,0) rectangle (57.2,65.2);
\draw[ipefat] (28.6,24.6)--(20.6,16.6)--(36.6,16.6)--(28.6,24.6);
\draw[ipefat] (28.6,40.6)--(28.6,24.6);
\draw[ipefat] (28.6,24.6)--(16.6,32.6)--(28.6,40.6);
\draw[ipefat] (28.6,40.6)--(40.6,32.6);
\draw[ipefat] (40.6,32.6)--(28.6,24.6);
\draw[ipefat] (40.6,32.6)--(48.6,48.6);
\draw[ipefat] (40.6,32.6)--(48.6,16.6);
\draw[ipefat] (16.6,32.6)--(8.6,48.6);
\draw[ipefat] (16.6,32.6)--(8.6,16.6);
\pwdisks{3}{28.6/40.6,28.6/24.6,20.6/16.6,36.6/16.6,40.6/32.6,16.6/32.6,8.6/48.6,12.6/40.6,12.6/24.6,8.6/16.6,48.6/16.6,44.6/24.6,44.6/40.6,48.6/48.6}
\path[draw=white,ipefat] (0.6,64.6)--(0.6,0.6)--(56.6,0.6)--(56.6,64.6)--cycle;}
\pwdeffig{14-3-2}{%
\useasboundingbox (0,0) rectangle (57.2,65.2);
\draw[ipefat] (28.6,40.6)--(20.6,32.6)--(28.6,24.6)--(36.6,32.6)--(28.6,40.6);
\draw[ipefat] (36.6,32.6)--(48.6,40.6)--(48.6,28.6)--(48.6,24.6)--(36.6,32.6);
\draw[ipefat] (20.6,32.6)--(8.6,40.6)--(8.6,24.6)--(20.6,32.6);
\draw[ipefat] (28.6,40.6)--(28.6,56.6);
\draw[ipefat] (28.6,24.6)--(20.6,8.6);
\draw[ipefat] (28.6,24.6)--(36.6,8.6);
\pwdisks{3}{28.6/40.6,28.6/48.6,28.6/56.6,20.6/32.6,8.6/40.6,8.6/24.6,28.6/24.6,28.6/24.6,24.6/16.6,20.6/8.6,36.6/8.6,32.6/16.6,36.6/32.6,48.6/40.6,48.6/24.6}
\path[draw=white,ipefat] (0.6,64.6)--(0.6,0.6)--(56.6,0.6)--(56.6,64.6)--cycle;}
\pwdeffig{14-3-3}{%
\useasboundingbox (0,0) rectangle (69.2,65.2);
\draw[ipefat] (36.6,40.6)--(36.6,24.6)--(52.6,24.6)--(52.6,40.6)--cycle;
\draw[ipefat] (36.6,40.6)--(24.6,32.6)--(36.6,24.6);
\pwdisks{3}{36.6/40.6,36.6/24.6,52.6/40.6,52.6/24.6}
\draw[ipefat] (36.6,24.6)--(28.6,12.6)--(44.6,12.6)--(36.6,24.6);
\pwdisks{3}{28.6/12.6,44.6/12.6}
\draw[ipefat] (52.6,24.6)--(60.6,16.6);
\draw[ipefat] (52.6,40.6)--(60.6,56.6);
\pwdisks{3}{56.6/48.6,60.6/56.6,60.6/16.6,24.6/32.6}
\draw[ipefat] (24.6,32.6)--(8.6,48.6);
\draw[ipefat] (24.6,32.6)--(8.6,16.6);
\pwdisks{3}{16.6/40.6,8.6/48.6,8.6/16.6,16.6/24.6}
\path[draw=white,ipefat] (0.6,64.6)--(0.6,0.6)--(68.6,0.6)--(68.6,64.6)--cycle;}
\pwdeffig{14-3-4}{%
\useasboundingbox (0,0) rectangle (69.2,65.2);
\pwdisks{3}{28.6/12.6}
\draw[ipefat] (36.6,40.6)--(48.6,44.6)--(60.6,32.6)--(48.6,20.6)--(36.6,24.6);
\pwdisks{3}{36.6/40.6,36.6/24.6,48.6/44.6,60.6/32.6,48.6/20.6}
\draw[ipefat] (36.6,40.6)--(36.6,24.6);
\draw[ipefat] (36.6,24.6)--(44.6,12.6)--(28.6,12.6)--(36.6,24.6);
\pwdisks{3}{44.6/12.6}
\draw[ipefat] (48.6,44.6)--(56.6,60.6);
\pwdisks{3}{52.6/52.6,56.6/60.6,24.6/32.6}
\draw[ipefat] (36.6,40.6)--(24.6,32.6);
\draw[ipefat] (24.6,32.6)--(36.6,24.6);
\draw[ipefat] (24.6,32.6)--(8.6,48.6);
\draw[ipefat] (24.6,32.6)--(8.6,16.6);
\pwdisks{3}{8.6/48.6,16.6/40.6,16.6/24.6,8.6/16.6}
\path[draw=white,ipefat] (0.6,64.6)--(0.6,0.6)--(68.6,0.6)--(68.6,64.6)--cycle;}
\pwdeffig{14-3-5}{%
\useasboundingbox (0,0) rectangle (65.2,65.2);
\draw[ipefat] (32.6,40.6)--(32.6,24.6)--(48.6,24.6)--(48.6,40.6)--cycle;
\draw[ipefat] (32.6,40.6)--(20.6,32.6)--(32.6,24.6);
\draw[ipefat] (48.6,24.6)--(56.6,8.6);
\pwdisks{3}{32.6/40.6,32.6/24.6,48.6/40.6,48.6/24.6,52.6/16.6,56.6/8.6}
\draw[ipefat] (32.6,40.6)--(40.6,56.6);
\draw[ipefat] (32.6,40.6)--(24.6,56.6);
\pwdisks{3}{36.6/48.6,40.6/56.6,24.6/56.6,28.6/48.6,20.6/32.6}
\draw[ipefat] (20.6,32.6)--(8.6,40.6)--(8.6,24.6)--(20.6,32.6);
\pwdisks{3}{8.6/40.6,8.6/24.6}
\draw[ipefat] (48.6,40.6)--(56.6,48.6);
\pwdisks{3}{56.6/48.6}
\path[draw=white,ipefat] (0.6,64.6)--(0.6,0.6)--(64.6,0.6)--(64.6,64.6)--cycle;}
\pwdeffig{14-3-6}{%
\useasboundingbox (0,0) rectangle (61.2,65.2);
\path[draw=white,ipefat] (44.6,36.6)--cycle;
\draw[ipefat] (32.6,40.6)--(20.6,32.6)--(32.6,24.6);
\pwdisks{3}{32.6/40.6,32.6/24.6}
\draw[ipefat] (32.6,40.6)--(40.6,56.6);
\draw[ipefat] (32.6,40.6)--(24.6,56.6);
\pwdisks{3}{36.6/48.6,40.6/56.6,24.6/56.6,28.6/48.6}
\draw[ipefat] (32.6,40.6)--(44.6,44.6)--(52.6,32.6)--(44.6,20.6)--(32.6,24.6);
\draw[ipefat] (32.6,40.6)--(32.6,24.6);
\draw[ipefat] (44.6,20.6)--(52.6,4.6);
\draw[ipefat] (44.6,20.6)--(52.6,4.6);
\pwdisks{3}{44.6/44.6,52.6/32.6,44.6/20.6,48.6/12.6,52.6/4.6,20.6/32.6}
\draw[ipefat] (20.6,32.6)--(8.6,40.6)--(8.6,24.6)--(20.6,32.6);
\pwdisks{3}{8.6/40.6,8.6/24.6}
\path[draw=white,ipefat] (0.6,64.6)--(0.6,0.6)--(60.6,0.6)--(60.6,64.6)--cycle;}
\pwdeffig{14-4-1}{%
\useasboundingbox (0,0) rectangle (61.2,65.2);
\pwdisks{3}{28.6/28.6,16.6/28.6,40.6/28.6}
\draw[ipefat] (28.6,28.6)--(20.6,12.6)--(36.6,12.6)--(28.6,28.6);
\pwdisks{3}{20.6/12.6,36.6/12.6}
\draw[ipefat] (36.6,40.6)--(44.6,56.6);
\draw[ipefat] (20.6,40.6)--(12.6,56.6);
\pwdisks{3}{20.6/40.6,16.6/48.6,12.6/56.6,44.6/56.6,40.6/48.6,36.6/40.6}
\draw[ipefat] (36.6,40.6)--(52.6,48.6);
\pwdisks{3}{44.6/44.6,52.6/48.6}
\draw[ipefat] (20.6,40.6)--(16.6,28.6)--(28.6,28.6)--(20.6,40.6)--(36.6,40.6)--(28.6,28.6)--(40.6,28.6)--(36.6,40.6);
\draw[ipefat] (16.6,28.6)--(8.6,20.6);
\pwdisks{3}{8.6/20.6}
\path[draw=white,ipefat] (0.6,64.6)--(0.6,0.6)--(60.6,0.6)--(60.6,64.6)--cycle;}
\pwdeffig{14-4-2}{%
\useasboundingbox (0,0) rectangle (61.2,65.2);
\pwdisks{3}{28.6/28.6,40.6/28.6}
\draw[ipefat] (28.6,28.6)--(20.6,12.6)--(36.6,12.6)--(28.6,28.6);
\draw[ipefat] (40.6,28.6)--(28.6,28.6);
\pwdisks{3}{20.6/12.6,36.6/12.6}
\draw[ipefat] (36.6,40.6)--(44.6,56.6);
\draw[ipefat] (20.6,40.6)--(12.6,56.6);
\pwdisks{3}{20.6/40.6,16.6/48.6,12.6/56.6,44.6/56.6,40.6/48.6,36.6/40.6}
\draw[ipefat] (36.6,40.6)--(52.6,48.6);
\pwdisks{3}{44.6/44.6,52.6/48.6}
\draw[ipefat] (20.6,40.6)--(36.6,40.6);
\draw[ipefat] (28.6,28.6)--(36.6,40.6);
\draw[ipefat] (36.6,40.6)--(40.6,28.6);
\draw[ipefat] (28.6,28.6)--(20.6,40.6);
\draw[ipefat] (28.6,28.6)--(16.6,20.6)--(8.6,32.6)--(20.6,40.6);
\pwdisks{3}{8.6/32.6,16.6/20.6}
\path[draw=white,ipefat] (0.6,64.6)--(0.6,0.6)--(60.6,0.6)--(60.6,64.6)--cycle;}
\pwdeffig{14-4-3}{%
\useasboundingbox (0,0) rectangle (57.2,65.2);
\pwdisks{3}{28.6/32.6,16.6/32.6,40.6/32.6}
\draw[ipefat] (28.6,32.6)--(20.6,8.6);
\draw[ipefat] (28.6,32.6)--(36.6,8.6);
\pwdisks{3}{24.6/20.6,20.6/8.6,36.6/8.6,32.6/20.6}
\draw[ipefat] (20.6,44.6)--(12.6,60.6);
\pwdisks{3}{20.6/44.6,16.6/52.6,12.6/60.6,36.6/44.6}
\draw[ipefat] (36.6,44.6)--(40.6,56.6)--(48.6,48.6)--(36.6,44.6);
\pwdisks{3}{48.6/48.6,40.6/56.6}
\draw[ipefat] (20.6,44.6)--(16.6,32.6)--(28.6,32.6)--(20.6,44.6)--(36.6,44.6)--(40.6,32.6)--(28.6,32.6)--(36.6,44.6);
\draw[ipefat] (16.6,32.6)--(8.6,24.6);
\pwdisks{3}{8.6/24.6}
\path[draw=white,ipefat] (0.6,64.6)--(0.6,0.6)--(56.6,0.6)--(56.6,64.6)--cycle;}
\pwdeffig{14-4-4}{%
\useasboundingbox (0,0) rectangle (57.2,65.2);
\pwdisks{3}{28.6/32.6,40.6/32.6}
\draw[ipefat] (40.6,32.6)--(28.6,32.6);
\draw[ipefat] (20.6,44.6)--(12.6,60.6);
\pwdisks{3}{20.6/44.6,16.6/52.6,12.6/60.6,36.6/44.6}
\draw[ipefat] (20.6,44.6)--(28.6,32.6)--(36.6,44.6)--(40.6,32.6);
\draw[ipefat] (36.6,44.6)--(20.6,44.6);
\draw[ipefat] (28.6,32.6)--(16.6,24.6)--(8.6,36.6)--(20.6,44.6);
\pwdisks{3}{8.6/36.6,16.6/24.6}
\draw[ipefat] (28.6,32.6)--(20.6,8.6);
\draw[ipefat] (28.6,32.6)--(36.6,8.6);
\pwdisks{3}{36.6/44.6,36.6/44.6}
\draw[ipefat] (36.6,44.6)--(40.6,56.6)--(48.6,48.6)--(36.6,44.6);
\pwdisks{3}{48.6/48.6,40.6/56.6,32.6/20.6,24.6/20.6,20.6/8.6,36.6/8.6}
\path[draw=white,ipefat] (0.6,64.6)--(0.6,0.6)--(56.6,0.6)--(56.6,64.6)--cycle;}
\pwdeffig{15-1-1}{%
\useasboundingbox (0,0) rectangle (73.2,65.2);
\draw[ipefat] (36.6,48.6)--(36.6,56.6);
\pwdisks{3}{24.6/40.6,36.6/48.6,36.6/56.6,48.6/40.6}
\draw[ipefat] (24.6,40.6)--(36.6,48.6)--(48.6,40.6)--(48.6,28.6)--(36.6,20.6)--(24.6,28.6)--(24.6,40.6);
\pwdisks{3}{36.6/20.6,48.6/28.6,24.6/28.6}
\draw[ipefat] (24.6,40.6)--(8.6,56.6);
\draw[ipefat] (48.6,40.6)--(64.6,56.6);
\draw[ipefat] (36.6,20.6)--(36.6,4.6);
\pwdisks{3}{56.6/48.6,64.6/56.6,16.6/48.6,8.6/56.6,36.6/12.6,36.6/4.6}
\draw[ipefat] (48.6,28.6)--(56.6,20.6);
\draw[ipefat] (24.6,28.6)--(16.6,20.6);
\pwdisks{3}{56.6/20.6,16.6/20.6}
\path[draw=white,ipefat] (0.6,64.6)--(0.6,0.6)--(72.6,0.6)--(72.6,64.6)--cycle;}
\pwdeffig{15-1-2}{%
\useasboundingbox (0,0) rectangle (65.2,65.2);
\pwdisks{3}{12.6/40.6,24.6/48.6,24.6/20.6,12.6/28.6}
\draw[ipefat] (24.6,48.6)--(36.6,44.6);
\draw[ipefat] (24.6,20.6)--(36.6,24.6);
\draw[ipefat] (24.6,48.6)--(12.6,40.6);
\draw[ipefat] (12.6,40.6)--(12.6,28.6);
\draw[ipefat] (12.6,28.6)--(24.6,20.6);
\draw[ipefat] (36.6,24.6)--(40.75,35.23)--(36.6,44.6);
\draw[ipefat] (36.6,44.6)--(44.6,52.6);
\draw[ipefat] (36.6,24.6)--(44.6,16.6);
\draw[ipefat] (40.68,35.21)--(56.68,35.21);
\pwdisks{3}{36.6/44.6,44.6/52.6,36.6/24.6,44.6/16.6,40.53/35.17,48.53/35.17,56.53/35.17}
\draw[ipefat] (24.6,48.6)--(8.6,56.6);
\draw[ipefat] (24.6,20.6)--(8.6,12.6);
\pwdisks{3}{16.6/52.6,8.6/56.6,16.6/16.6,8.6/12.6}
\path[draw=white,ipefat] (0.6,64.6)--(0.6,0.6)--(64.6,0.6)--(64.6,64.6)--cycle;}
\pwdeffig{15-1-3}{%
\useasboundingbox (0,0) rectangle (65.2,65.2);
\draw[ipefat] (20.6,44.6)--(16.6,32.6)--(20.6,20.6)--(32.6,16.6)--(44.6,20.6)--(48.6,32.6)--(44.6,44.6)--(32.6,48.6)--(20.6,44.6);
\draw[ipefat] (32.6,16.6)--(32.6,8.6);
\draw[ipefat] (20.6,20.6)--(8.6,8.6);
\draw[ipefat] (44.6,20.6)--(56.6,8.6);
\draw[ipefat] (32.6,48.6)--(32.6,60.6);
\pwdisks{3}{32.6/60.6,32.6/48.6,20.6/44.6,16.6/32.6,44.6/44.6,48.6/32.6,44.6/20.6,32.6/16.6,20.6/20.6,8.6/8.6,32.6/8.6,56.6/8.6,32.69/54.82,14.45/14.32,50.68/14.61}
\path[draw=white,ipefat] (0.6,64.6)--(0.6,0.6)--(64.6,0.6)--(64.6,64.6)--cycle;}
\pwdeffig{15-1-4}{%
\useasboundingbox (0,0) rectangle (65.2,65.2);
\draw[ipefat] (20.6,20.6)--(8.6,8.6);
\draw[ipefat] (44.6,20.6)--(56.6,8.6);
\draw[ipefat] (32.6,48.6)--(32.6,60.6);
\pwdisks{3}{32.6/60.6,32.6/48.6,20.6/44.6,16.6/32.6,44.6/44.6,48.6/32.6,44.6/20.6,20.6/20.6,8.6/8.6,56.6/8.6,32.69/54.82,14.45/14.32,50.68/14.61}
\draw[ipefat] (32.6,48.6)--(20.6,44.6)--(16.6,32.6)--(20.6,20.6)--(28.6,16.6)--(36.6,16.6)--(44.6,20.6)--(48.6,32.6)--(44.6,44.6);
\draw[ipefat] (44.6,44.6)--(32.6,48.6);
\pwdisks{3}{28.6/16.6,36.6/16.6}
\path[draw=white,ipefat] (0.6,64.6)--(0.6,0.6)--(64.6,0.6)--(64.6,64.6)--cycle;}
\pwdeffig{15-1-5}{%
\useasboundingbox (0,0) rectangle (57.2,65.2);
\draw[ipefat] (28.6,44.6)--(16.6,36.6)--(20.6,24.6)--(36.6,24.6)--(40.6,36.6)--(28.6,44.6);
\draw[ipefat] (40.6,36.6)--(48.6,52.6);
\draw[ipefat] (16.6,36.6)--(8.6,52.6);
\draw[ipefat] (20.6,24.6)--(12.6,8.6);
\draw[ipefat] (28.6,44.6)--(28.6,60.6);
\pwdisks{3}{20.6/24.6,36.6/24.6,40.6/36.6,28.6/44.6,16.6/36.6,12.6/44.6,8.6/52.6,28.6/60.6,28.6/52.6,44.6/44.6,48.6/52.6}
\draw[ipefat] (36.6,24.6)--(44.6,8.6);
\pwdisks{3}{16.6/16.6,12.6/8.6,40.6/16.6,44.6/8.6}
\path[draw=white,ipefat] (0.6,64.6)--(0.6,0.6)--(56.6,0.6)--(56.6,64.6)--cycle;}
\pwdeffig{15-2-1}{%
\useasboundingbox (0,0) rectangle (73.2,65.2);
\path[draw=white,ipefat] (0.6,64.6)--(0.6,0.6)--(72.6,0.6)--(72.6,64.6)--cycle;
\draw[ipefat] (60.6,32.6)--(60.6,24.6);
\draw[ipefat] (28.6,32.6)--(36.6,44.6)--(44.6,32.6)--cycle;
\pwdisks{3}{36.6/44.6,44.6/32.6,28.6/32.6}
\draw[ipefat] (36.6,44.6)--(28.6,56.6)--(44.6,56.6)--(36.6,44.6);
\pwdisks{3}{44.6/56.6,28.6/56.6}
\draw[ipefat] (28.6,32.6)--(20.6,24.6);
\draw[ipefat] (44.6,32.6)--(52.6,24.6);
\pwdisks{3}{12.6/32.6,12.6/24.6,20.6/16.6,28.6/16.6,44.6/16.6,52.6/16.6,60.6/24.6,60.6/32.6}
\draw[ipefat] (20.6,24.6)--(12.6,16.6);
\pwdisks{3}{12.6/16.6,60.6/16.6}
\draw[ipefat] (52.6,24.6)--(60.6,16.6);
\draw[ipefat] (60.6,24.6)--(60.6,16.6);
\draw[ipefat] (60.6,16.6)--(52.6,16.6);
\draw[ipefat] (20.6,16.6)--(12.6,16.6);
\draw[ipefat] (12.6,16.6)--(12.6,24.6);
\draw[ipefat] (12.6,32.6)--(12.6,24.6);
\draw[ipefat] (20.6,16.6)--(28.6,16.6);
\draw[ipefat] (44.6,16.6)--(52.6,16.6);}
\pwdeffig{15-2-2}{%
\useasboundingbox (0,0) rectangle (65.2,65.2);
\draw[ipefat] (24.6,40.6)--(24.6,24.6)--(40.6,24.6)--(40.6,40.6)--cycle;
\draw[ipefat] (24.6,24.6)--(8.6,24.6);
\draw[ipefat] (24.6,24.6)--(24.6,8.6);
\draw[ipefat] (40.6,40.6)--(40.6,56.6);
\draw[ipefat] (40.6,40.6)--(56.6,40.6);
\draw[ipefat] (40.6,24.6)--(44.6,8.6)--(56.6,20.6)--(40.6,24.6);
\draw[ipefat] (24.6,40.6)--(16.6,48.6);
\pwdisks{3}{24.6/40.6,16.6/48.6,8.6/24.6,16.6/24.6,24.6/24.6,24.6/16.6,24.6/8.6,40.6/24.6,40.6/40.6,40.6/48.6,40.6/56.6,48.6/40.6,56.6/40.6,56.6/20.6,44.6/8.6}
\path[draw=white,ipefat] (0.6,64.6)--(0.6,0.6)--(64.6,0.6)--(64.6,64.6)--cycle;}
\pwdeffig{15-2-3}{%
\useasboundingbox (0,0) rectangle (73.2,65.2);
\draw[ipefat] (24.6,28.6)--(8.6,36.6);
\draw[ipefat] (24.6,28.6)--(8.6,20.6);
\draw[ipefat] (48.6,28.6)--(64.6,36.6);
\draw[ipefat] (48.6,28.6)--(64.6,20.6);
\draw[ipefat] (36.6,36.6)--(28.6,48.6)--(44.6,48.6)--(36.6,36.6);
\draw[ipefat] (24.6,28.6)--(36.6,36.6)--(48.6,28.6)--(44.6,16.6)--(28.6,16.6)--(24.6,28.6);
\pwdisks{3}{28.6/48.6,44.6/48.6,36.6/36.6,24.6/28.6,16.6/32.6,8.6/36.6,8.6/20.6,16.6/24.6,28.6/16.6,44.6/16.6,48.6/28.6,56.6/32.6,64.6/36.6,64.6/20.6,56.6/24.6}
\path[draw=white,ipefat] (0.6,64.6)--(0.6,0.6)--(72.6,0.6)--(72.6,64.6)--cycle;}
\pwdeffig{15-2-4}{%
\useasboundingbox (0,0) rectangle (69.2,65.2);
\draw[ipefat] (44.6,36.6)--(60.6,44.6);
\draw[ipefat] (44.6,36.6)--(60.6,28.6);
\draw[ipefat] (32.6,44.6)--(24.6,56.6)--(40.6,56.6)--(32.6,44.6);
\draw[ipefat] (20.6,36.6)--(32.6,44.6)--(44.6,36.6)--(40.6,24.6)--(24.6,24.6)--(20.6,36.6);
\pwdisks{3}{24.6/56.6,40.6/56.6,32.6/44.6,20.6/36.6,24.6/24.6,40.6/24.6,44.6/36.6,52.6/40.6,60.6/44.6,60.6/28.6,52.6/32.6}
\draw[ipefat] (24.6,24.6)--(8.6,8.6);
\pwdisks{3}{16.6/16.6,8.6/8.6}
\draw[ipefat] (20.6,36.6)--(12.6,44.6);
\draw[ipefat] (40.6,24.6)--(48.6,16.6);
\pwdisks{3}{12.6/44.6,48.6/16.6}
\path[draw=white,ipefat] (0.6,64.6)--(0.6,0.6)--(68.6,0.6)--(68.6,64.6)--cycle;}
\pwdeffig{15-2-5}{%
\useasboundingbox (0,0) rectangle (65.2,65.2);
\path[draw=white,ipefat] (0.6,64.6)--(0.6,0.6)--(64.6,0.6)--(64.6,64.6)--cycle;
\pwdisks{3}{28.6/44.6,16.6/36.6,40.6/36.6}
\draw[ipefat] (16.6,36.6)--(8.6,44.6);
\pwdisks{3}{8.6/44.6}
\draw[ipefat] (16.6,36.6)--(28.6,44.6)--(40.6,36.6)--(40.6,24.6)--(28.6,16.6)--(16.6,24.6)--(16.6,36.6);
\draw[ipefat] (16.6,24.6)--(8.6,8.6);
\pwdisks{3}{12.6/16.6,8.6/8.6,16.6/24.6,28.6/16.6,40.6/24.6}
\draw[ipefat] (40.6,36.6)--(52.6,44.6)--(52.6,28.6)--(40.6,36.6);
\draw[ipefat] (28.6,44.6)--(20.6,60.6);
\draw[ipefat] (28.6,44.6)--(36.6,60.6);
\pwdisks{3}{24.6/52.6,20.6/60.6,36.6/60.6,32.6/52.6,52.6/44.6,52.6/28.6}}
\pwdeffig{15-2-6}{%
\useasboundingbox (0,0) rectangle (65.2,65.2);
\draw[ipefat] (40.6,36.6)--(56.6,44.6);
\draw[ipefat] (40.6,36.6)--(56.6,28.6);
\draw[ipefat] (28.6,44.6)--(20.6,56.6)--(36.6,56.6)--(28.6,44.6);
\pwdisks{3}{20.6/56.6,36.6/56.6,28.6/44.6,16.6/36.6,40.6/36.6,48.6/40.6,56.6/44.6,56.6/28.6,48.6/32.6}
\draw[ipefat] (16.6,36.6)--(8.6,44.6);
\pwdisks{3}{8.6/44.6}
\draw[ipefat] (16.6,36.6)--(28.6,44.6)--(40.6,36.6)--(40.6,24.6)--(28.6,16.6)--(16.6,24.6)--(16.6,36.6);
\draw[ipefat] (16.6,24.6)--(8.6,8.6);
\pwdisks{3}{12.6/16.6,8.6/8.6,16.6/24.6,28.6/16.6,40.6/24.6}
\path[draw=white,ipefat] (0.6,64.6)--(0.6,0.6)--(64.6,0.6)--(64.6,64.6)--cycle;}
\pwdeffig{15-2-7}{%
\useasboundingbox (0,0) rectangle (57.2,65.2);
\draw[ipefat] (32.6,40.6)--(48.6,48.6);
\draw[ipefat] (32.6,40.6)--(48.6,32.6);
\draw[ipefat] (20.6,48.6)--(12.6,60.6)--(28.6,60.6)--(20.6,48.6);
\pwdisks{3}{12.6/60.6,28.6/60.6,20.6/48.6,8.6/40.6,32.6/40.6,40.6/44.6,48.6/48.6,48.6/32.6,40.6/36.6,8.6/28.6,32.6/28.6,16.6/20.6,24.6/20.6}
\draw[ipefat] (20.6,48.6)--(8.6,40.6)--(8.6,28.6)--(16.6,20.6)--(24.6,20.6)--(32.6,28.6)--(32.6,40.6)--(20.6,48.6);
\draw[ipefat] (16.6,20.6)--(12.6,12.6);
\pwdisks{3}{12.6/12.6}
\draw[ipefat] (12.6,12.6)--(8.6,4.6);
\pwdisks{3}{8.6/4.6}
\path[draw=white,ipefat] (0.6,64.6)--(0.6,0.6)--(56.6,0.6)--(56.6,64.6)--cycle;}
\pwdeffig{15-3-1}{%
\useasboundingbox (0,0) rectangle (53.2,65.2);
\draw[ipefat] (20.6,40.6)--(20.6,24.6)--(36.6,24.6)--(36.6,40.6)--cycle;
\draw[ipefat] (20.6,40.6)--(8.6,32.6)--(20.6,24.6);
\pwdisks{3}{20.6/40.6,20.6/24.6,36.6/40.6,36.6/24.6,8.6/32.6}
\draw[ipefat] (20.6,24.6)--(12.6,12.6)--(28.6,12.6)--(20.6,24.6);
\draw[ipefat] (20.6,40.6)--(12.6,56.6);
\draw[ipefat] (20.6,40.6)--(28.6,56.6);
\draw[ipefat] (36.6,40.6)--(44.6,56.6);
\draw[ipefat] (44.6,8.6)--(36.6,24.6);
\pwdisks{3}{12.6/56.6,16.6/48.6,24.6/48.6,28.6/56.6,44.6/56.6,40.6/48.6,40.6/16.6,44.6/8.6,28.6/12.6,12.6/12.6}
\path[draw=white,ipefat] (0.6,64.6)--(0.6,0.6)--(52.6,0.6)--(52.6,64.6)--cycle;}
\pwdeffig{15-3-2}{%
\useasboundingbox (0,0) rectangle (53.2,65.2);
\draw[ipefat] (24.6,20.6)--(16.6,12.6)--(32.6,12.6)--(24.6,20.6);
\draw[ipefat] (24.6,36.6)--(24.6,20.6);
\draw[ipefat] (24.6,20.6)--(12.6,28.6)--(24.6,36.6);
\draw[ipefat] (24.6,36.6)--(36.6,28.6);
\draw[ipefat] (36.6,28.6)--(24.6,20.6);
\draw[ipefat] (36.6,28.6)--(44.6,44.6);
\draw[ipefat] (36.6,28.6)--(44.6,12.6);
\pwdisks{3}{24.6/36.6,24.6/20.6,16.6/12.6,32.6/12.6,36.6/28.6,12.6/28.6,44.6/12.6,40.6/20.6,40.6/36.6,44.6/44.6}
\draw[ipefat] (24.6,36.6)--(24.6,44.6);
\draw[ipefat] (24.6,44.6)--(40.6,52.6);
\draw[ipefat] (24.6,44.6)--(8.6,52.6);
\pwdisks{3}{8.6/52.6,16.6/48.6,24.6/44.6,32.6/48.6,40.6/52.6}
\path[draw=white,ipefat] (0.6,64.6)--(0.6,0.6)--(52.6,0.6)--(52.6,64.6)--cycle;}
\pwdeffig{15-3-3}{%
\useasboundingbox (0,0) rectangle (57.2,65.2);
\draw[ipefat] (28.6,20.6)--(20.6,12.6)--(36.6,12.6)--(28.6,20.6);
\draw[ipefat] (28.6,36.6)--(28.6,20.6);
\draw[ipefat] (28.6,20.6)--(16.6,28.6)--(28.6,36.6);
\draw[ipefat] (28.6,36.6)--(40.6,28.6);
\draw[ipefat] (40.6,28.6)--(28.6,20.6);
\draw[ipefat] (40.6,28.6)--(48.6,44.6);
\draw[ipefat] (40.6,28.6)--(48.6,12.6);
\pwdisks{3}{28.6/36.6,28.6/20.6,20.6/12.6,36.6/12.6,40.6/28.6,16.6/28.6,48.6/12.6,44.6/20.6,44.6/36.6,48.6/44.6,12.6/52.6,44.6/52.6}
\draw[ipefat] (28.6,36.6)--(12.6,52.6);
\draw[ipefat] (28.6,36.6)--(44.6,52.6);
\pwdisks{3}{20.6/44.6,36.6/44.6}
\draw[ipefat] (16.6,28.6)--(8.6,28.6);
\pwdisks{3}{8.6/28.6}
\path[draw=white,ipefat] (0.6,64.6)--(0.6,0.6)--(56.6,0.6)--(56.6,64.6)--cycle;}
\pwdeffig{15-3-4}{%
\useasboundingbox (0,0) rectangle (53.2,65.2);
\draw[ipefat] (24.6,20.6)--(16.6,12.6)--(32.6,12.6)--(24.6,20.6);
\draw[ipefat] (24.6,36.6)--(24.6,20.6);
\draw[ipefat] (24.6,36.6)--(36.6,28.6);
\draw[ipefat] (36.6,28.6)--(24.6,20.6);
\draw[ipefat] (36.6,28.6)--(44.6,44.6);
\draw[ipefat] (36.6,28.6)--(44.6,12.6);
\pwdisks{3}{24.6/36.6,24.6/20.6,16.6/12.6,32.6/12.6,36.6/28.6,44.6/12.6,40.6/20.6,40.6/36.6,44.6/44.6,8.6/52.6,40.6/52.6}
\draw[ipefat] (24.6,36.6)--(8.6,52.6);
\draw[ipefat] (24.6,36.6)--(40.6,52.6);
\pwdisks{3}{16.6/44.6,32.6/44.6}
\draw[ipefat] (24.6,36.6)--(8.6,36.6)--(8.6,20.6)--(24.6,20.6);
\pwdisks{3}{8.6/36.6,8.6/20.6}
\path[draw=white,ipefat] (0.6,64.6)--(0.6,0.6)--(52.6,0.6)--(52.6,64.6)--cycle;}
\pwdeffig{15-4-1}{%
\useasboundingbox (0,0) rectangle (65.2,65.2);
\pwdisks{3}{32.6/24.6,20.6/24.6,44.6/24.6}
\draw[ipefat] (40.6,36.6)--(48.6,52.6);
\draw[ipefat] (24.6,36.6)--(16.6,52.6);
\pwdisks{3}{24.6/36.6,20.6/44.6,16.6/52.6,48.6/52.6,44.6/44.6,40.6/36.6}
\draw[ipefat] (24.6,36.6)--(20.6,24.6)--(32.6,24.6)--(24.6,36.6)--(40.6,36.6)--(32.6,24.6)--(44.6,24.6)--(40.6,36.6);
\draw[ipefat] (32.6,24.6)--(24.6,12.6)--(40.6,12.6)--(32.6,24.6);
\draw[ipefat] (40.6,36.6)--(56.6,44.6);
\draw[ipefat] (24.6,36.6)--(8.6,44.6);
\pwdisks{3}{8.6/44.6,16.6/40.6,48.6/40.6,56.6/44.6,40.6/12.6,24.6/12.6}
\path[draw=white,ipefat] (0.6,64.6)--(0.6,0.6)--(64.6,0.6)--(64.6,64.6)--cycle;}
\pwdeffig{16-2-1}{%
\useasboundingbox (0,0) rectangle (73.2,65.2);
\path[draw=white,ipefat] (0.6,64.6)--(0.6,0.6)--(72.6,0.6)--(72.6,64.6)--cycle;
\draw[ipefat] (24.6,28.6)--(32.6,40.6)--(40.6,28.6)--cycle;
\draw[ipefat] (32.6,40.6)--(24.6,52.6)--(40.6,52.6)--cycle;
\pwdisks{3}{24.6/52.6,40.6/52.6,32.6/40.6,40.6/28.6,24.6/28.6}
\draw[ipefat] (24.6,28.6)--(16.6,20.6);
\draw[ipefat] (24.6,28.6)--(8.6,28.6);
\draw[ipefat] (16.6,20.6)--(8.6,12.6);
\draw[ipefat] (24.6,28.6)--(24.6,12.6);
\pwdisks{3}{8.6/12.6,16.6/20.6,8.6/28.6,24.6/20.6,24.6/12.6,16.6/28.6}
\draw[ipefat] (40.6,28.6)--(48.6,20.6);
\draw[ipefat] (48.6,12.6)--(40.6,12.6);
\pwdisks{3}{40.6/12.6}
\draw[ipefat] (48.6,20.6)--(56.6,12.6);
\draw[ipefat] (56.6,16.6)--(56.6,28.6);
\draw[ipefat] (56.6,16.6)--(56.6,12.6);
\draw[ipefat] (56.6,12.6)--(48.6,12.6);
\pwdisks{3}{56.6/12.6,56.6/20.6,56.6/28.6,48.6/12.6}}
\pwdeffig{16-2-2}{%
\useasboundingbox (0,0) rectangle (69.2,65.2);
\draw[ipefat] (36.6,40.6)--(36.6,24.6)--(52.6,24.6)--(52.6,40.6)--cycle;
\draw[ipefat] (36.6,40.6)--(24.6,32.6)--(36.6,24.6);
\pwdisks{3}{36.6/40.6,36.6/24.6,52.6/40.6,52.6/24.6,24.6/32.6}
\draw[ipefat] (36.6,40.6)--(28.6,56.6);
\draw[ipefat] (36.6,40.6)--(44.6,56.6);
\draw[ipefat] (60.6,8.6)--(52.6,24.6);
\pwdisks{3}{28.6/56.6,32.6/48.6,40.6/48.6,44.6/56.6,56.6/16.6,60.6/8.6,60.6/48.6}
\draw[ipefat] (52.6,40.6)--(60.6,48.6);
\draw[ipefat] (24.6,32.6)--(8.6,40.6);
\draw[ipefat] (24.6,32.6)--(8.6,24.6);
\pwdisks{3}{8.6/40.6,16.6/36.6,16.6/28.6,8.6/24.6}
\path[draw=white,ipefat] (0.6,64.6)--(0.6,0.6)--(68.6,0.6)--(68.6,64.6)--cycle;}
\pwdeffig{16-2-3}{%
\useasboundingbox (0,0) rectangle (69.2,65.2);
\draw[ipefat] (36.6,40.6)--(24.6,32.6)--(36.6,24.6);
\pwdisks{3}{36.6/40.6,36.6/24.6,52.6/24.6,24.6/32.6}
\draw[ipefat] (36.6,40.6)--(28.6,56.6);
\draw[ipefat] (36.6,40.6)--(44.6,56.6);
\draw[ipefat] (60.6,8.6)--(52.6,24.6);
\pwdisks{3}{28.6/56.6,32.6/48.6,40.6/48.6,44.6/56.6,56.6/16.6,60.6/8.6}
\draw[ipefat] (36.6,40.6)--(48.6,44.6)--(56.6,36.6)--(52.6,24.6);
\draw[ipefat] (36.6,40.6)--(36.6,24.6);
\draw[ipefat] (36.6,24.6)--(52.6,24.6);
\pwdisks{3}{24.6/32.6}
\draw[ipefat] (24.6,32.6)--(8.6,40.6);
\draw[ipefat] (24.6,32.6)--(8.6,24.6);
\pwdisks{3}{8.6/40.6,16.6/36.6,16.6/28.6,8.6/24.6,48.6/44.6,56.6/36.6}
\path[draw=white,ipefat] (0.6,64.6)--(0.6,0.6)--(68.6,0.6)--(68.6,64.6)--cycle;}
\pwdeffig{16-2-4}{%
\useasboundingbox (0,0) rectangle (65.2,65.2);
\pwdisks{3}{36.6/48.6}
\path[draw=white,ipefat] (0.6,64.6)--(0.6,0.6)--(64.6,0.6)--(64.6,64.6)--cycle;
\draw[ipefat] (32.6,40.6)--(24.6,32.6)--(32.6,24.6)--(40.6,32.6)--(32.6,40.6);
\draw[ipefat] (32.6,24.6)--(24.6,12.6)--(40.6,12.6)--(32.6,24.6);
\draw[ipefat] (40.6,32.6)--(56.6,40.6);
\draw[ipefat] (40.6,32.6)--(56.6,24.6);
\pwdisks{3}{24.6/32.6,32.6/40.6,32.6/24.6,24.6/12.6,40.6/12.6,40.6/32.6,48.6/36.6,56.6/40.6,56.6/24.6,48.6/28.6}
\draw[ipefat] (32.6,40.6)--(24.6,56.6);
\draw[ipefat] (32.6,40.6)--(40.6,56.6);
\draw[ipefat] (24.6,32.6)--(8.6,32.6);
\pwdisks{3}{40.6/56.6,24.6/56.6,28.6/48.6,16.6/32.6,8.6/32.6}}
\pwdeffig{16-2-5}{%
\useasboundingbox (0,0) rectangle (57.2,65.2);
\draw[ipefat] (32.6,44.6)--(24.6,36.6)--(32.6,28.6)--(40.6,36.6)--(32.6,44.6);
\draw[ipefat] (24.6,36.6)--(8.6,44.6);
\draw[ipefat] (24.6,36.6)--(8.6,28.6);
\pwdisks{3}{16.6/40.6,8.6/44.6,8.6/28.6,16.6/32.6,24.6/36.6,32.6/44.6,32.6/52.6,32.6/28.6,40.6/36.6,48.6/40.6,48.6/32.6}
\draw[ipefat] (32.6,52.6)--(32.6,44.6);
\draw[ipefat] (40.6,36.6)--(48.6,40.6)--(48.6,32.6);
\draw[ipefat] (48.6,32.6)--(40.6,36.6);
\draw[ipefat] (32.6,28.6)--(32.6,20.6);
\draw[ipefat] (32.6,20.6)--(16.6,12.6);
\draw[ipefat] (32.6,20.6)--(48.6,12.6);
\pwdisks{3}{32.6/20.6,40.6/16.6,48.6/12.6,24.6/16.6,16.6/12.6}
\path[draw=white,ipefat] (0.6,64.6)--(0.6,0.6)--(56.6,0.6)--(56.6,64.6)--cycle;}
\pwdeffig{16-2-6}{%
\useasboundingbox (0,0) rectangle (57.2,65.2);
\draw[ipefat] (24.6,36.6)--(8.6,44.6);
\draw[ipefat] (24.6,36.6)--(8.6,28.6);
\pwdisks{3}{16.6/40.6,8.6/44.6,8.6/28.6,16.6/32.6,24.6/36.6,32.6/28.6,40.6/36.6,48.6/40.6,48.6/32.6}
\draw[ipefat] (40.6,36.6)--(48.6,40.6)--(48.6,32.6);
\draw[ipefat] (48.6,32.6)--(40.6,36.6);
\draw[ipefat] (32.6,28.6)--(32.6,20.6);
\draw[ipefat] (32.6,20.6)--(16.6,12.6);
\draw[ipefat] (32.6,20.6)--(48.6,12.6);
\pwdisks{3}{32.6/20.6,40.6/16.6,48.6/12.6,24.6/16.6,16.6/12.6}
\draw[ipefat] (24.6,36.6)--(28.6,44.6)--(36.6,44.6)--(40.6,36.6)--(32.6,28.6)--(24.6,36.6);
\pwdisks{3}{28.6/44.6,36.6/44.6}
\path[draw=white,ipefat] (0.6,64.6)--(0.6,0.6)--(56.6,0.6)--(56.6,64.6)--cycle;}
\pwdeffig{16-3-1}{%
\useasboundingbox (0,0) rectangle (53.2,65.2);
\draw[ipefat] (24.6,16.6)--(16.6,8.6)--(32.6,8.6)--(24.6,16.6);
\draw[ipefat] (24.6,32.6)--(24.6,16.6);
\draw[ipefat] (24.6,16.6)--(12.6,24.6)--(24.6,32.6);
\draw[ipefat] (24.6,32.6)--(36.6,24.6);
\draw[ipefat] (36.6,24.6)--(24.6,16.6);
\draw[ipefat] (36.6,24.6)--(44.6,40.6);
\draw[ipefat] (36.6,24.6)--(44.6,8.6);
\pwdisks{3}{24.6/32.6,24.6/16.6,16.6/8.6,32.6/8.6,36.6/24.6,12.6/24.6,44.6/8.6,40.6/16.6,40.6/32.6,44.6/40.6}
\draw[ipefat] (24.6,32.6)--(24.6,48.6);
\draw[ipefat] (24.6,32.6)--(8.6,48.6);
\draw[ipefat] (24.6,32.6)--(40.6,48.6);
\pwdisks{3}{8.6/48.6,16.6/40.6,24.6/48.6,24.6/40.6,32.6/40.6,40.6/48.6}
\path[draw=white,ipefat] (0.6,64.6)--(0.6,0.6)--(52.6,0.6)--(52.6,64.6)--cycle;}
\pwdeffig{16-3-2}{%
\useasboundingbox (0,0) rectangle (61.2,65.2);
\pwdisks{3}{28.6/24.6,16.6/24.6,40.6/24.6}
\draw[ipefat] (36.6,36.6)--(44.6,52.6);
\draw[ipefat] (20.6,36.6)--(12.6,52.6);
\pwdisks{3}{20.6/36.6,16.6/44.6,12.6/52.6,44.6/52.6,40.6/44.6,36.6/36.6}
\draw[ipefat] (20.6,36.6)--(16.6,24.6)--(28.6,24.6)--(20.6,36.6)--(36.6,36.6)--(28.6,24.6)--(40.6,24.6)--(36.6,36.6);
\draw[ipefat] (36.6,36.6)--(52.6,44.6);
\pwdisks{3}{44.6/40.6,52.6/44.6}
\draw[ipefat] (28.6,24.6)--(20.6,8.6);
\draw[ipefat] (28.6,24.6)--(36.6,8.6);
\pwdisks{3}{24.6/16.6,20.6/8.6,32.6/16.6,36.6/8.6}
\draw[ipefat] (16.6,24.6)--(8.6,16.6);
\pwdisks{3}{8.6/16.6}
\path[draw=white,ipefat] (0.6,64.6)--(0.6,0.6)--(60.6,0.6)--(60.6,64.6)--cycle;}
\pwdeffig{16-3-3}{%
\useasboundingbox (0,0) rectangle (61.2,65.2);
\pwdisks{3}{28.6/24.6,40.6/24.6}
\draw[ipefat] (36.6,36.6)--(44.6,52.6);
\draw[ipefat] (20.6,36.6)--(12.6,52.6);
\pwdisks{3}{20.6/36.6,16.6/44.6,12.6/52.6,44.6/52.6,40.6/44.6,36.6/36.6}
\draw[ipefat] (36.6,36.6)--(52.6,44.6);
\pwdisks{3}{44.6/40.6,52.6/44.6}
\draw[ipefat] (28.6,24.6)--(20.6,8.6);
\draw[ipefat] (28.6,24.6)--(36.6,8.6);
\pwdisks{3}{24.6/16.6,20.6/8.6,32.6/16.6,36.6/8.6}
\draw[ipefat] (20.6,36.6)--(36.6,36.6)--(40.6,24.6);
\draw[ipefat] (40.6,24.6)--(28.6,24.6)--(36.6,36.6);
\draw[ipefat] (28.6,24.6)--(20.6,36.6);
\draw[ipefat] (20.6,36.6)--(8.6,28.6)--(16.6,16.6)--(28.6,24.6);
\pwdisks{3}{8.6/28.6,16.6/16.6}
\path[draw=white,ipefat] (0.6,64.6)--(0.6,0.6)--(60.6,0.6)--(60.6,64.6)--cycle;}
\pwdeffig{17-1-1}{%
\useasboundingbox (0,0) rectangle (65.2,65.2);
\draw[ipefat] (32.6,44.6)--(20.6,36.6)--(24.6,24.6)--(40.6,24.6)--(44.6,36.6)--(32.6,44.6);
\draw[ipefat] (32.6,44.6)--(32.6,60.6);
\pwdisks{3}{24.6/24.6,40.6/24.6,44.6/36.6,32.6/44.6,20.6/36.6,32.6/60.6,32.6/52.6}
\draw[ipefat] (44.6,36.6)--(52.6,44.6);
\draw[ipefat] (20.6,36.6)--(12.6,44.6);
\pwdisks{3}{12.6/44.6,52.6/44.6}
\draw[ipefat] (24.6,24.6)--(16.6,8.6);
\draw[ipefat] (24.6,24.6)--(8.6,16.6);
\draw[ipefat] (40.6,24.6)--(48.6,8.6);
\draw[ipefat] (40.6,24.6)--(56.6,16.6);
\pwdisks{3}{16.6/20.6,8.6/16.6,20.6/16.6,16.6/8.6,44.6/16.6,48.6/20.6,56.6/16.6,48.6/8.6}
\path[draw=white,ipefat] (0.6,64.6)--(0.6,0.6)--(64.6,0.6)--(64.6,64.6)--cycle;}
\pwdeffig{17-1-2}{%
\useasboundingbox (0,0) rectangle (65.2,65.2);
\draw[ipefat] (32.6,44.6)--(32.6,60.6);
\pwdisks{3}{24.6/24.6,40.6/24.6,44.6/36.6,32.6/44.6,32.6/60.6,32.6/52.6}
\draw[ipefat] (44.6,36.6)--(52.6,44.6);
\pwdisks{3}{52.6/44.6}
\draw[ipefat] (24.6,24.6)--(16.6,8.6);
\draw[ipefat] (24.6,24.6)--(8.6,16.6);
\draw[ipefat] (40.6,24.6)--(48.6,8.6);
\draw[ipefat] (40.6,24.6)--(56.6,16.6);
\pwdisks{3}{16.6/20.6,8.6/16.6,20.6/16.6,16.6/8.6,44.6/16.6,48.6/20.6,56.6/16.6,48.6/8.6}
\draw[ipefat] (24.6,24.6)--(40.6,24.6)--(44.6,36.6)--(32.6,44.6)--(24.6,40.6)--(20.6,32.6)--(24.6,24.6);
\pwdisks{3}{24.6/40.6,20.6/32.6}
\path[draw=white,ipefat] (0.6,64.6)--(0.6,0.6)--(64.6,0.6)--(64.6,64.6)--cycle;}
\pwdeffig{17-1-3}{%
\useasboundingbox (0,0) rectangle (65.2,65.2);
\draw[ipefat] (24.6,24.6)--(40.6,24.6)--(44.6,32.6)--(40.6,40.6)--(32.6,44.6)--(24.6,40.6)--(20.6,32.6)--(24.6,24.6);
\draw[ipefat] (32.6,44.6)--(32.6,60.6);
\pwdisks{3}{32.6/44.6,32.6/52.6,32.6/60.6,24.6/40.6,40.6/40.6,44.6/32.6,20.6/32.6,24.6/24.6,40.6/24.6,24.6/24.6,40.6/24.6}
\draw[ipefat] (24.6,24.6)--(16.6,8.6);
\draw[ipefat] (24.6,24.6)--(8.6,16.6);
\draw[ipefat] (40.6,24.6)--(48.6,8.6);
\draw[ipefat] (40.6,24.6)--(56.6,16.6);
\pwdisks{3}{16.6/20.6,8.6/16.6,20.6/16.6,16.6/8.6,44.6/16.6,48.6/20.6,56.6/16.6,48.6/8.6}
\path[draw=white,ipefat] (0.6,64.6)--(0.6,0.6)--(64.6,0.6)--(64.6,64.6)--cycle;}
\pwdeffig{17-2-1}{%
\useasboundingbox (0,0) rectangle (65.2,65.2);
\pwdisks{3}{24.6/56.6,40.6/56.6,32.6/40.6,24.6/24.6,40.6/24.6}
\draw[ipefat] (24.6,56.6)--(40.6,56.6)--(24.6,24.6)--(40.6,24.6)--(24.6,56.6);
\draw[ipefat] (24.6,24.6)--(8.6,24.6);
\draw[ipefat] (24.6,24.6)--(8.6,8.6);
\draw[ipefat] (24.6,24.6)--(24.6,8.6);
\draw[ipefat] (40.6,24.6)--(40.6,8.6);
\draw[ipefat] (40.6,24.6)--(56.6,8.6);
\draw[ipefat] (40.6,24.6)--(56.6,24.6);
\pwdisks{3}{48.6/24.6,56.6/24.6,48.6/16.6,56.6/8.6,40.6/8.6,40.6/16.6,24.6/16.6,16.6/16.6,8.6/24.6,16.6/24.6,8.6/8.6,24.6/8.6}
\path[draw=white,ipefat] (0.6,64.6)--(0.6,0.6)--(64.6,0.6)--(64.6,64.6)--cycle;}
\pwdeffig{17-2-2}{%
\useasboundingbox (0,0) rectangle (53.2,65.2);
\path[draw=white,ipefat] (0.6,64.6)--(0.6,0.6)--(52.6,0.6)--(52.6,64.6)--cycle;
\draw[ipefat] (20.6,40.6)--(20.6,24.6)--(36.6,24.6)--(36.6,40.6)--cycle;
\draw[ipefat] (20.6,40.6)--(8.6,32.6)--(20.6,24.6);
\pwdisks{3}{20.6/40.6,20.6/24.6,36.6/40.6,36.6/24.6,8.6/32.6}
\draw[ipefat] (20.6,40.6)--(12.6,56.6);
\draw[ipefat] (20.6,40.6)--(28.6,56.6);
\draw[ipefat] (44.6,8.6)--(36.6,24.6);
\pwdisks{3}{12.6/56.6,16.6/48.6,24.6/48.6,28.6/56.6,40.6/16.6,44.6/8.6}
\draw[ipefat] (12.6,8.6)--(20.6,24.6);
\draw[ipefat] (28.6,8.6)--(20.6,24.6);
\pwdisks{3}{16.6/16.6,12.6/8.6,24.6/16.6,28.6/8.6}
\draw[ipefat] (36.6,40.6)--(44.6,56.6);
\pwdisks{3}{44.6/56.6,40.6/48.6}}
\pwdeffig{17-2-3}{%
\useasboundingbox (0,0) rectangle (61.2,65.2);
\draw[ipefat] (20.6,40.6)--(20.6,24.6)--(36.6,24.6)--(36.6,40.6)--cycle;
\pwdisks{3}{20.6/40.6,20.6/24.6,36.6/40.6,36.6/24.6}
\draw[ipefat] (36.6,40.6)--(44.6,56.6);
\pwdisks{3}{44.6/56.6,40.6/48.6}
\draw[ipefat] (36.6,40.6)--(52.6,48.6);
\pwdisks{3}{44.6/44.6,52.6/48.6}
\draw[ipefat] (20.6,40.6)--(12.6,48.6);
\pwdisks{3}{12.6/48.6}
\draw[ipefat] (20.6,24.6)--(8.6,24.6)--(20.6,12.6)--(20.6,24.6);
\pwdisks{3}{8.6/24.6,20.6/12.6}
\draw[ipefat] (36.6,24.6)--(36.6,8.6);
\draw[ipefat] (36.6,24.6)--(52.6,24.6);
\draw[ipefat] (36.6,24.6)--(52.6,8.6);
\pwdisks{3}{44.6/16.6,44.6/24.6,36.6/16.6,36.6/8.6,52.6/8.6,52.6/24.6}
\path[draw=white,ipefat] (0.6,64.6)--(0.6,0.6)--(60.6,0.6)--(60.6,64.6)--cycle;}
\pwdeffig{17-2-4}{%
\useasboundingbox (0,0) rectangle (65.2,65.2);
\draw[ipefat] (32.6,44.6)--(20.6,36.6)--(24.6,24.6)--(40.6,24.6)--(44.6,36.6)--(32.6,44.6);
\pwdisks{3}{24.6/24.6,40.6/24.6,44.6/36.6,32.6/44.6,20.6/36.6}
\draw[ipefat] (40.6,24.6)--(48.6,8.6);
\draw[ipefat] (40.6,24.6)--(56.6,16.6);
\pwdisks{3}{44.6/16.6,48.6/20.6,56.6/16.6,48.6/8.6}
\draw[ipefat] (24.6,24.6)--(24.6,8.6);
\draw[ipefat] (24.6,24.6)--(8.6,8.6);
\draw[ipefat] (24.6,24.6)--(8.6,24.6);
\draw[ipefat] (20.6,36.6)--(16.6,48.6)--(8.6,36.6)--(20.6,36.6);
\pwdisks{3}{16.6/48.6,8.6/36.6,8.6/24.6,8.6/8.6,24.6/8.6,24.6/16.6,16.6/16.6}
\path[draw=white,ipefat] (0.6,64.6)--(0.6,0.6)--(64.6,0.6)--(64.6,64.6)--cycle;
\pwdisks{3}{16.6/24.6}}
\pwdeffig{17-2-5}{%
\useasboundingbox (0,0) rectangle (65.2,65.2);
\path[draw=white,ipefat] (0.6,64.6)--(0.6,0.6)--(64.6,0.6)--(64.6,64.6)--cycle;
\draw[ipefat] (32.6,36.6)--(32.6,28.6);
\pwdisks{3}{32.6/36.6,32.6/28.6}
\draw[ipefat] (32.6,28.6)--(16.6,12.6);
\draw[ipefat] (32.6,28.6)--(48.6,12.6);
\pwdisks{3}{40.6/20.6,48.6/12.6,24.6/20.6,16.6/12.6}
\draw[ipefat] (32.6,36.6)--(20.6,44.6)--(32.6,52.6)--(44.6,44.6)--(32.6,36.6);
\pwdisks{3}{32.6/52.6}
\draw[ipefat] (20.6,44.6)--(8.6,52.6);
\draw[ipefat] (20.6,44.6)--(8.6,36.6);
\pwdisks{3}{20.6/44.6,8.6/52.6,8.6/36.6,14.71/48.57,14.5/40.57}
\draw[ipefat] (44.6,44.6)--(56.6,52.6);
\draw[ipefat] (44.6,44.6)--(56.6,36.6);
\pwdisks{3}{50.4/48.44,50.71/40.45,56.6/52.6,56.6/36.6}
\draw[ipefat] (32.6,52.6)--(32.6,36.6);
\pwdisks{3}{44.6/44.6}}
\pwdeffig{17-2-6}{%
\useasboundingbox (0,0) rectangle (65.2,65.2);
\path[draw=white,ipefat] (0.6,64.6)--(0.6,0.6)--(64.6,0.6)--(64.6,64.6)--cycle;
\pwdisks{3}{32.6/24.6}
\draw[ipefat] (32.6,24.6)--(20.6,32.6)--(32.6,40.6)--(44.6,32.6)--(32.6,24.6);
\pwdisks{3}{32.6/40.6}
\draw[ipefat] (20.6,32.6)--(8.6,40.6);
\draw[ipefat] (20.6,32.6)--(8.6,24.6);
\pwdisks{3}{20.6/32.6,8.6/40.6,8.6/24.6,14.71/36.57,14.5/28.57}
\draw[ipefat] (32.6,40.6)--(32.6,24.6);
\draw[ipefat] (44.6,32.6)--(52.6,32.6);
\draw[ipefat] (32.6,24.6)--(16.6,8.6);
\draw[ipefat] (32.6,24.6)--(48.6,8.6);
\pwdisks{3}{40.6/16.6,48.6/8.6,24.6/16.6,16.6/8.6,44.6/32.6,52.6/32.6}
\draw[ipefat] (32.6,40.6)--(16.6,56.6);
\draw[ipefat] (32.6,40.6)--(48.6,56.6);
\pwdisks{3}{16.6/56.6,24.6/48.6,40.6/48.6,48.6/56.6}}
\pwdeffig{17-2-7}{%
\useasboundingbox (0,0) rectangle (53.2,65.2);
\draw[ipefat] (32.6,40.6)--(32.6,24.6)--(48.6,24.6)--(48.6,40.6)--cycle;
\draw[ipefat] (32.6,40.6)--(20.6,32.6)--(32.6,24.6);
\pwdisks{3}{32.6/40.6,32.6/24.6,48.6/40.6,48.6/24.6,20.6/32.6}
\draw[ipefat] (32.6,40.6)--(24.6,56.6);
\draw[ipefat] (32.6,40.6)--(40.6,56.6);
\pwdisks{3}{24.6/56.6,28.6/48.6,36.6/48.6,40.6/56.6}
\draw[ipefat] (24.6,8.6)--(32.6,24.6);
\draw[ipefat] (40.6,8.6)--(32.6,24.6);
\pwdisks{3}{28.6/16.6,24.6/8.6,36.6/16.6,40.6/8.6}
\draw[ipefat] (20.6,32.6)--(4.6,48.6);
\draw[ipefat] (20.6,32.6)--(4.6,16.6);
\pwdisks{3}{4.6/48.6,12.6/40.6,12.6/24.6,4.6/16.6}
\path[draw=white,ipefat] (0.6,64.6)--(0.6,0.6)--(52.6,0.6)--(52.6,64.6)--cycle;}
\pwdeffig{18-1-1}{%
\useasboundingbox (0,0) rectangle (65.2,65.2);
\draw[ipefat] (24.6,56.6)--(32.6,44.6)--(40.6,56.6)--(24.6,56.6);
\draw[ipefat] (32.6,44.6)--(32.6,36.6);
\draw[ipefat] (32.6,36.6)--(24.6,28.6);
\draw[ipefat] (32.6,36.6)--(40.6,28.6);
\draw[ipefat] (40.6,28.6)--(56.6,28.6);
\draw[ipefat] (40.6,28.6)--(56.6,12.6);
\draw[ipefat] (40.6,28.6)--(40.6,12.6);
\draw[ipefat] (24.6,28.6)--(24.6,12.6);
\draw[ipefat] (24.6,28.6)--(8.6,12.6);
\draw[ipefat] (24.6,28.6)--(8.6,28.6);
\pwdisks{3}{24.6/56.6,40.6/56.6,32.6/44.6,32.6/36.6,40.6/28.6,48.6/20.6,56.6/28.6,56.6/12.6,40.6/12.6,40.6/20.6,24.6/20.6,16.6/20.6,8.6/12.6,24.6/12.6,24.6/28.6,8.6/28.6}
\path[draw=white,ipefat] (0.6,64.6)--(0.6,0.6)--(64.6,0.6)--(64.6,64.6)--cycle;
\pwdisks{3}{16.6/28.6,48.6/28.6}}
\pwdeffig{18-1-2}{%
\useasboundingbox (0,0) rectangle (65.2,65.2);
\draw[ipefat] (24.6,56.6)--(32.6,44.6)--(40.6,56.6)--(24.6,56.6);
\draw[ipefat] (32.6,44.6)--(32.6,36.6);
\draw[ipefat] (32.6,36.6)--(24.6,28.6);
\draw[ipefat] (24.6,28.6)--(24.6,12.6);
\draw[ipefat] (24.6,28.6)--(8.6,12.6);
\draw[ipefat] (24.6,28.6)--(8.6,28.6);
\pwdisks{3}{24.6/56.6,40.6/56.6,32.6/44.6,32.6/36.6,24.6/20.6,16.6/20.6,8.6/12.6,24.6/12.6,24.6/28.6,8.6/28.6}
\path[draw=white,ipefat] (0.6,64.6)--(0.6,0.6)--(64.6,0.6)--(64.6,64.6)--cycle;
\draw[ipefat] (32.6,36.6)--(56.6,12.6);
\pwdisks{3}{40.6/28.6,48.6/20.6,56.6/12.6}
\draw[ipefat] (56.6,12.6)--(56.6,28.6);
\draw[ipefat] (56.6,12.6)--(40.6,12.6);
\pwdisks{3}{56.6/20.6,56.6/28.6,48.6/12.6,40.6/12.6,16.6/28.6}}
\pwdeffig{18-1-3}{%
\useasboundingbox (0,0) rectangle (69.2,65.2);
\path[draw=white,ipefat] (44.6,28.6)--(52.6,36.6);
\pwdisks{3}{52.6/36.6,44.6/28.6}
\draw[ipefat] (52.6,36.6)--(44.6,28.6);
\draw[ipefat] (28.6,56.6)--(36.6,44.6)--(44.6,56.6)--(28.6,56.6);
\draw[ipefat] (36.6,44.6)--(36.6,36.6);
\draw[ipefat] (36.6,36.6)--(28.6,28.6);
\draw[ipefat] (28.6,28.6)--(28.6,12.6);
\draw[ipefat] (28.6,28.6)--(12.6,12.6);
\draw[ipefat] (28.6,28.6)--(12.6,28.6);
\pwdisks{3}{28.6/56.6,44.6/56.6,36.6/44.6,36.6/36.6,28.6/20.6,20.6/20.6,12.6/12.6,28.6/12.6,28.6/28.6,12.6/28.6,44.6/28.6,60.6/28.6}
\draw[ipefat] (36.6,36.6)--(52.6,20.6);
\draw[ipefat] (52.6,20.6)--(60.6,20.6)--(60.6,28.6);
\draw[ipefat] (52.6,20.6)--(52.6,12.6)--(44.6,12.6);
\pwdisks{3}{52.6/20.6,60.6/20.6,52.6/12.6,44.6/12.6}
\path[draw=white,ipefat] (0.6,64.6)--(0.6,0.6)--(68.6,0.6)--(68.6,64.6)--cycle;
\pwdisks{3}{20.6/28.6}}
\pwdeffig{18-1-4}{%
\useasboundingbox (0,0) rectangle (65.2,65.2);
\draw[ipefat] (24.6,56.6)--(32.6,44.6)--(40.6,56.6)--(24.6,56.6);
\draw[ipefat] (32.6,44.6)--(32.6,36.6);
\draw[ipefat] (32.6,36.6)--(24.6,28.6);
\draw[ipefat] (24.6,28.6)--(8.6,12.6);
\pwdisks{3}{24.6/56.6,40.6/56.6,32.6/44.6,32.6/36.6,16.6/20.6,8.6/12.6,24.6/12.6,24.6/28.6,8.6/28.6}
\path[draw=white,ipefat] (0.6,64.6)--(0.6,0.6)--(64.6,0.6)--(64.6,64.6)--cycle;
\draw[ipefat] (32.6,36.6)--(56.6,12.6);
\pwdisks{3}{40.6/28.6,48.6/20.6,56.6/12.6}
\draw[ipefat] (56.6,12.6)--(56.6,28.6);
\draw[ipefat] (56.6,12.6)--(40.6,12.6);
\pwdisks{3}{56.6/20.6,56.6/28.6,48.6/12.6,40.6/12.6}
\path[draw=white,ipefat] (8.6,28.6)--(8.6,12.6);
\draw[ipefat] (8.6,12.6)--(24.6,12.6);
\draw[ipefat] (8.6,28.6)--(8.6,12.6);
\draw[ipefat] (8.6,12.6)--(24.6,12.6);
\pwdisks{3}{8.6/20.6,16.6/12.6}}
\pwdeffig{18-1-5}{%
\useasboundingbox (0,0) rectangle (69.2,65.2);
\draw[ipefat] (28.6,56.6)--(36.6,44.6)--(44.6,56.6)--(28.6,56.6);
\draw[ipefat] (36.6,44.6)--(36.6,36.6);
\draw[ipefat] (36.6,36.6)--(28.6,28.6);
\draw[ipefat] (28.6,28.6)--(12.6,12.6);
\pwdisks{3}{28.6/56.6,44.6/56.6,36.6/44.6,36.6/36.6,20.6/20.6,12.6/12.6,28.6/12.6,28.6/28.6,12.6/28.6}
\path[draw=white,ipefat] (12.6,28.6)--(12.6,12.6);
\draw[ipefat] (12.6,12.6)--(28.6,12.6);
\draw[ipefat] (12.6,28.6)--(12.6,12.6);
\draw[ipefat] (12.6,12.6)--(28.6,12.6);
\pwdisks{3}{12.6/20.6,20.6/12.6}
\path[draw=white,ipefat] (44.6,28.6)--(52.6,36.6);
\pwdisks{3}{52.6/36.6,44.6/28.6}
\draw[ipefat] (52.6,36.6)--(44.6,28.6);
\pwdisks{3}{44.6/28.6,60.6/28.6}
\draw[ipefat] (36.6,36.6)--(52.6,20.6);
\draw[ipefat] (52.6,20.6)--(60.6,20.6)--(60.6,28.6);
\draw[ipefat] (52.6,20.6)--(52.6,12.6)--(44.6,12.6);
\pwdisks{3}{52.6/20.6,60.6/20.6,52.6/12.6,44.6/12.6}
\path[draw=white,ipefat] (0.6,64.6)--(0.6,0.6)--(68.6,0.6)--(68.6,64.6)--cycle;}
\pwdeffig{18-1-6}{%
\useasboundingbox (0,0) rectangle (69.2,65.2);
\draw[ipefat] (28.6,56.6)--(36.6,44.6)--(44.6,56.6)--(28.6,56.6);
\draw[ipefat] (36.6,44.6)--(36.6,36.6);
\draw[ipefat] (36.6,36.6)--(28.6,28.6);
\pwdisks{3}{28.6/56.6,44.6/56.6,36.6/44.6,36.6/36.6}
\path[draw=white,ipefat] (44.6,28.6)--(52.6,36.6);
\pwdisks{3}{52.6/36.6,44.6/28.6}
\draw[ipefat] (52.6,36.6)--(44.6,28.6);
\pwdisks{3}{44.6/28.6,60.6/28.6}
\draw[ipefat] (36.6,36.6)--(52.6,20.6);
\draw[ipefat] (52.6,20.6)--(60.6,20.6)--(60.6,28.6);
\draw[ipefat] (52.6,20.6)--(52.6,12.6)--(44.6,12.6);
\pwdisks{3}{52.6/20.6,60.6/20.6,52.6/12.6,44.6/12.6}
\path[draw=white,ipefat] (0.6,64.6)--(0.6,0.6)--(68.6,0.6)--(68.6,64.6)--cycle;
\draw[ipefat] (28.6,28.6)--(20.6,20.6);
\draw[ipefat] (20.6,20.6)--(20.6,12.6);
\draw[ipefat] (20.6,12.6)--(28.6,12.6);
\draw[ipefat] (20.6,20.6)--(12.6,20.6);
\draw[ipefat] (12.6,20.6)--(12.6,28.6);
\pwdisks{3}{12.6/28.6,12.6/20.6,20.6/20.6,20.6/12.6,28.6/12.6,28.6/28.6}
\draw[ipefat] (28.6,28.6)--(20.6,36.6);
\pwdisks{3}{20.6/36.6}}
\pwdeffig{18-1-7}{%
\useasboundingbox (0,0) rectangle (65.2,65.2);
\pwdisks{3}{32.6/40.6}
\path[draw=white,ipefat] (0.6,64.6)--(0.6,0.6)--(64.6,0.6)--(64.6,64.6)--cycle;
\draw[ipefat] (24.6,24.6)--(32.6,40.6)--(40.6,24.6)--(24.6,24.6);
\draw[ipefat] (32.6,40.6)--(32.6,48.6);
\draw[ipefat] (32.6,48.6)--(48.6,56.6);
\draw[ipefat] (32.6,48.6)--(16.6,56.6);
\pwdisks{3}{16.6/56.6,32.6/48.6,24.6/52.6,40.6/52.6,48.6/56.6}
\draw[ipefat] (24.6,24.6)--(8.6,8.6);
\draw[ipefat] (40.6,24.6)--(56.6,8.6);
\draw[ipefat] (56.6,8.6)--(40.6,8.6);
\draw[ipefat] (56.6,8.6)--(56.6,24.6);
\draw[ipefat] (8.6,24.6)--(8.6,8.6);
\draw[ipefat] (8.6,8.6)--(24.6,8.6);
\pwdisks{3}{8.6/24.6,8.6/16.6,8.6/8.6,24.6/24.6,40.6/24.6,56.6/8.6,56.6/24.6,40.6/8.6,24.6/8.6,16.6/8.6,48.6/8.6,56.6/16.6}}
\pwdeffig{18-1-8}{%
\useasboundingbox (0,0) rectangle (65.2,65.2);
\draw[ipefat] (32.6,40.6)--(24.6,32.6)--(32.6,24.6)--(40.6,32.6)--(32.6,40.6);
\draw[ipefat] (32.6,40.6)--(32.6,56.6);
\draw[ipefat] (32.6,24.6)--(48.6,8.6);
\draw[ipefat] (40.6,32.6)--(56.6,16.6);
\draw[ipefat] (40.6,32.6)--(56.6,48.6);
\draw[ipefat] (32.6,24.6)--(16.6,8.6);
\draw[ipefat] (24.6,32.6)--(8.6,48.6);
\draw[ipefat] (24.6,32.6)--(8.6,16.6);
\pwdisks{3}{32.6/40.6,32.6/48.6,32.6/56.6,56.6/48.6,48.6/40.6,40.6/32.6,32.6/24.6,24.6/32.6,16.6/40.6,8.6/48.6,16.6/24.6,8.6/16.6,16.6/8.6,24.6/16.6,48.6/8.6,56.6/16.6,48.6/24.6,40.6/16.6}
\path[draw=white,ipefat] (0.6,64.6)--(0.6,0.6)--(64.6,0.6)--(64.6,64.6)--cycle;}
\pwdeffig{18-1-9}{%
\useasboundingbox (0,0) rectangle (65.2,65.2);
\path[draw=white,ipefat] (0.6,64.6)--(0.6,0.6)--(64.6,0.6)--(64.6,64.6)--cycle;
\draw[ipefat] (32.6,48.6)--(24.6,40.6)--(32.6,32.6)--(40.6,40.6)--(32.6,48.6);
\draw[ipefat] (40.6,40.6)--(56.6,24.6);
\draw[ipefat] (40.6,40.6)--(56.6,56.6);
\draw[ipefat] (24.6,40.6)--(8.6,56.6);
\draw[ipefat] (24.6,40.6)--(8.6,24.6);
\pwdisks{3}{32.6/48.6,32.6/56.6,56.6/56.6,48.6/48.6,40.6/40.6,32.6/32.6,24.6/40.6,16.6/48.6,8.6/56.6,16.6/32.6,8.6/24.6,56.6/24.6,48.6/32.6}
\path[draw=white,ipefat] (32.6,56.6)--(32.6,48.6);
\pwdisks{3}{16.6/8.6,24.6/16.6,48.6/8.6,40.6/16.6}
\draw[ipefat] (32.6,56.6)--(32.6,48.6);
\draw[ipefat] (32.6,24.6)--(48.6,8.6);
\draw[ipefat] (16.6,8.6)--(32.6,24.6);
\draw[ipefat] (32.6,32.6)--(32.6,24.6);
\pwdisks{3}{32.6/24.6}}
\pwdeffig{18-1-10}{%
\useasboundingbox (0,0) rectangle (65.2,65.2);
\path[draw=white,ipefat] (0.6,64.6)--(0.6,0.6)--(64.6,0.6)--(64.6,64.6)--cycle;
\draw[ipefat] (40.6,40.6)--(56.6,24.6);
\draw[ipefat] (40.6,40.6)--(56.6,56.6);
\draw[ipefat] (24.6,40.6)--(8.6,56.6);
\draw[ipefat] (24.6,40.6)--(8.6,24.6);
\pwdisks{3}{56.6/56.6,48.6/48.6,40.6/40.6,32.6/32.6,24.6/40.6,16.6/48.6,8.6/56.6,16.6/32.6,8.6/24.6,56.6/24.6,48.6/32.6,16.6/8.6,24.6/16.6,48.6/8.6,40.6/16.6}
\draw[ipefat] (32.6,24.6)--(48.6,8.6);
\draw[ipefat] (16.6,8.6)--(32.6,24.6);
\draw[ipefat] (32.6,32.6)--(32.6,24.6);
\pwdisks{3}{32.6/24.6}
\draw[ipefat] (24.6,40.6)--(32.6,32.6)--(40.6,40.6)--(36.6,48.6)--(28.6,48.6)--(24.6,40.6);
\pwdisks{3}{28.6/48.6,36.6/48.6}}
\pwdeffig{18-2-1}{%
\useasboundingbox (0,0) rectangle (69.2,65.2);
\pwdisks{3}{32.6/24.6}
\draw[ipefat] (32.6,24.6)--(20.6,32.6)--(32.6,40.6)--(44.6,32.6)--(32.6,24.6);
\pwdisks{3}{32.6/40.6,20.6/32.6}
\draw[ipefat] (32.6,40.6)--(32.6,24.6);
\pwdisks{3}{44.6/32.6}
\draw[ipefat] (44.6,32.6)--(60.6,48.6);
\draw[ipefat] (44.6,32.6)--(60.6,16.6);
\pwdisks{3}{60.6/48.6,52.6/40.6,52.6/24.6,60.6/16.6}
\draw[ipefat] (32.6,40.6)--(32.6,48.6);
\draw[ipefat] (32.6,24.6)--(32.6,16.6);
\draw[ipefat] (32.6,48.6)--(56.6,56.6);
\draw[ipefat] (32.6,48.6)--(8.6,56.6);
\draw[ipefat] (32.6,16.6)--(56.6,8.6);
\draw[ipefat] (32.6,16.6)--(8.6,8.6);
\pwdisks{3}{8.6/56.6,20.6/52.6,32.6/48.6,44.6/52.6,56.6/56.6,56.6/8.6,44.6/12.6,32.6/16.6,20.6/12.6,8.6/8.6}
\path[draw=white,ipefat] (0.6,64.6)--(0.6,0.6)--(68.6,0.6)--(68.6,64.6)--cycle;}
\pwdeffig{18-2-2}{%
\useasboundingbox (0,0) rectangle (73.2,65.2);
\pwdisks{3}{36.6/28.6}
\draw[ipefat] (36.6,28.6)--(24.6,36.6)--(36.6,44.6)--(48.6,36.6)--(36.6,28.6);
\pwdisks{3}{36.6/44.6,24.6/36.6}
\draw[ipefat] (36.6,44.6)--(36.6,28.6);
\pwdisks{3}{48.6/36.6}
\draw[ipefat] (48.6,36.6)--(64.6,52.6);
\draw[ipefat] (48.6,36.6)--(64.6,20.6);
\pwdisks{3}{64.6/52.6,56.6/44.6,56.6/28.6,64.6/20.6}
\draw[ipefat] (24.6,36.6)--(8.6,52.6);
\draw[ipefat] (24.6,36.6)--(8.6,20.6);
\pwdisks{3}{16.6/44.6,8.6/52.6,16.6/28.6,8.6/20.6}
\draw[ipefat] (36.6,28.6)--(52.6,12.6);
\draw[ipefat] (36.6,28.6)--(36.6,12.6);
\draw[ipefat] (36.6,28.6)--(20.6,12.6);
\pwdisks{3}{28.6/20.6,20.6/12.6,36.6/12.6,36.6/20.6,44.6/20.6,52.6/12.6}
\path[draw=white,ipefat] (0.6,64.6)--(0.6,0.6)--(72.6,0.6)--(72.6,64.6)--cycle;}
\pwdeffig{18-3-1}{%
\useasboundingbox (0,0) rectangle (65.2,65.2);
\path[draw=white,ipefat] (0.6,64.6)--(0.6,0.6)--(64.6,0.6)--(64.6,64.6)--cycle;
\pwdisks{3}{32.6/24.6,20.6/24.6,44.6/24.6}
\draw[ipefat] (40.6,36.6)--(48.6,52.6);
\draw[ipefat] (24.6,36.6)--(16.6,52.6);
\pwdisks{3}{24.6/36.6,20.6/44.6,16.6/52.6,48.6/52.6,44.6/44.6,40.6/36.6}
\draw[ipefat] (24.6,36.6)--(20.6,24.6)--(32.6,24.6)--(24.6,36.6)--(40.6,36.6)--(32.6,24.6)--(44.6,24.6)--(40.6,36.6);
\draw[ipefat] (40.6,36.6)--(56.6,44.6);
\draw[ipefat] (24.6,36.6)--(8.6,44.6);
\pwdisks{3}{8.6/44.6,16.6/40.6,48.6/40.6,56.6/44.6}
\draw[ipefat] (32.6,24.6)--(32.6,16.6);
\pwdisks{3}{32.6/16.6}
\draw[ipefat] (32.6,16.6)--(16.6,8.6);
\draw[ipefat] (32.6,16.6)--(48.6,8.6);
\pwdisks{3}{24.6/12.6,16.6/8.6,40.6/12.6,48.6/8.6}}
\pwdeffig{19-1-1}{%
\useasboundingbox (0,0) rectangle (65.2,65.2);
\pwdisks{3}{32.6/40.6,24.6/24.6,40.6/24.6}
\draw[ipefat] (24.6,24.6)--(32.6,40.6)--(40.6,24.6)--(24.6,24.6);
\draw[ipefat] (40.6,24.6)--(48.6,16.6);
\draw[ipefat] (24.6,8.6)--(16.6,8.6);
\draw[ipefat] (8.6,16.6)--(8.6,24.6);
\pwdisks{3}{8.6/24.6,8.6/16.6,16.6/8.6,24.6/8.6}
\draw[ipefat] (32.6,40.6)--(48.6,48.6);
\draw[ipefat] (32.6,40.6)--(16.6,48.6);
\pwdisks{3}{16.6/48.6,32.6/40.6,24.6/44.6,40.6/44.6,48.6/48.6}
\path[draw=white,ipefat] (32.6,56.6)--(32.6,40.6);
\pwdisks{3}{32.6/56.6}
\draw[ipefat] (32.6,56.6)--(32.6,40.6);
\pwdisks{3}{32.6/48.6}
\path[draw=white,ipefat] (0.6,64.6)--(0.6,0.6)--(64.6,0.6)--(64.6,64.6)--cycle;
\draw[ipefat] (8.6,16.6)--(8.6,8.6);
\draw[ipefat] (8.6,8.6)--(16.6,8.6);
\draw[ipefat] (8.6,8.6)--(24.6,24.6);
\draw[ipefat] (48.6,16.6)--(56.6,8.6);
\draw[ipefat] (56.6,8.6)--(56.6,24.6);
\draw[ipefat] (56.6,8.6)--(40.6,8.6);
\pwdisks{3}{8.6/8.6,40.6/8.6,48.6/8.6,56.6/8.6,56.6/16.6,56.6/24.6}}
\pwdeffig{19-1-2}{%
\useasboundingbox (0,0) rectangle (65.2,65.2);
\path[draw=white,ipefat] (0.6,64.6)--(0.6,0.6)--(64.6,0.6)--(64.6,64.6)--cycle;
\draw[ipefat] (32.6,44.6)--(24.6,36.6)--(32.6,28.6)--(40.6,36.6)--(32.6,44.6);
\draw[ipefat] (40.6,36.6)--(56.6,20.6);
\draw[ipefat] (40.6,36.6)--(56.6,52.6);
\draw[ipefat] (24.6,36.6)--(8.6,52.6);
\draw[ipefat] (24.6,36.6)--(8.6,20.6);
\pwdisks{3}{32.6/44.6,32.6/52.6,56.6/52.6,48.6/44.6,40.6/36.6,32.6/28.6,24.6/36.6,16.6/44.6,8.6/52.6,16.6/28.6,8.6/20.6,56.6/20.6,48.6/28.6}
\path[draw=white,ipefat] (32.6,52.6)--(32.6,44.6);
\draw[ipefat] (32.6,52.6)--(32.6,44.6);
\pwdisks{3}{32.6/20.6,16.6/12.6,24.6/20.6,48.6/12.6,40.6/20.6}
\draw[ipefat] (32.6,28.6)--(48.6,12.6);
\draw[ipefat] (16.6,12.6)--(32.6,28.6);
\pwdisks{3}{32.6/28.6}
\draw[ipefat] (32.6,28.6)--(32.6,12.6);
\pwdisks{3}{32.6/12.6}}
\pwdeffig{19-1-3}{%
\useasboundingbox (0,0) rectangle (65.2,65.2);
\path[draw=white,ipefat] (0.6,64.6)--(0.6,0.6)--(64.6,0.6)--(64.6,64.6)--cycle;
\draw[ipefat] (40.6,36.6)--(56.6,20.6);
\draw[ipefat] (40.6,36.6)--(56.6,52.6);
\draw[ipefat] (24.6,36.6)--(8.6,52.6);
\draw[ipefat] (24.6,36.6)--(8.6,20.6);
\pwdisks{3}{56.6/52.6,48.6/44.6,40.6/36.6,32.6/28.6,24.6/36.6,16.6/44.6,8.6/52.6,16.6/28.6,8.6/20.6,56.6/20.6,48.6/28.6,32.6/20.6,16.6/12.6,24.6/20.6,48.6/12.6,40.6/20.6}
\draw[ipefat] (32.6,28.6)--(48.6,12.6);
\draw[ipefat] (16.6,12.6)--(32.6,28.6);
\pwdisks{3}{32.6/28.6}
\draw[ipefat] (32.6,28.6)--(32.6,12.6);
\pwdisks{3}{32.6/12.6}
\draw[ipefat] (24.6,36.6)--(32.6,28.6)--(40.6,36.6)--(36.6,44.6)--(28.6,44.6)--(24.6,36.6);
\pwdisks{3}{28.6/44.6,36.6/44.6}}
\pwdeffig{19-2-1}{%
\useasboundingbox (0,0) rectangle (69.2,65.2);
\path[draw=white,ipefat] (0.6,64.6)--(0.6,0.6)--(68.6,0.6)--(68.6,64.6)--cycle;
\pwdisks{3}{32.6/24.6}
\draw[ipefat] (32.6,24.6)--(20.6,32.6)--(32.6,40.6)--(44.6,32.6)--(32.6,24.6);
\pwdisks{3}{32.6/40.6,20.6/32.6}
\draw[ipefat] (32.6,40.6)--(32.6,24.6);
\pwdisks{3}{44.6/32.6}
\draw[ipefat] (44.6,32.6)--(60.6,48.6);
\draw[ipefat] (44.6,32.6)--(60.6,16.6);
\pwdisks{3}{60.6/48.6,52.6/40.6,52.6/24.6,60.6/16.6}
\draw[ipefat] (32.6,24.6)--(48.6,8.6);
\draw[ipefat] (32.6,24.6)--(32.6,8.6);
\draw[ipefat] (32.6,24.6)--(16.6,8.6);
\pwdisks{3}{24.6/16.6,16.6/8.6,32.6/8.6,32.6/16.6,40.6/16.6,48.6/8.6}
\draw[ipefat] (32.6,48.6)--(32.6,40.6);
\draw[ipefat] (32.6,48.6)--(48.6,56.6);
\draw[ipefat] (32.6,48.6)--(16.6,56.6);
\pwdisks{3}{32.6/48.6,40.6/52.6,48.6/56.6,24.6/52.6,16.6/56.6}}
\pwdeffig{19-3-1}{%
\useasboundingbox (0,0) rectangle (65.2,65.2);
\path[draw=white,ipefat] (0.6,64.6)--(0.6,0.6)--(64.6,0.6)--(64.6,64.6)--cycle;
\pwdisks{3}{32.6/24.6,20.6/24.6,44.6/24.6}
\draw[ipefat] (40.6,36.6)--(48.6,52.6);
\draw[ipefat] (24.6,36.6)--(16.6,52.6);
\pwdisks{3}{24.6/36.6,20.6/44.6,16.6/52.6,48.6/52.6,44.6/44.6,40.6/36.6}
\draw[ipefat] (24.6,36.6)--(20.6,24.6)--(32.6,24.6)--(24.6,36.6)--(40.6,36.6)--(32.6,24.6)--(44.6,24.6)--(40.6,36.6);
\draw[ipefat] (40.6,36.6)--(56.6,44.6);
\draw[ipefat] (24.6,36.6)--(8.6,44.6);
\pwdisks{3}{8.6/44.6,16.6/40.6,48.6/40.6,56.6/44.6}
\draw[ipefat] (32.6,24.6)--(32.6,8.6);
\draw[ipefat] (32.6,24.6)--(48.6,8.6);
\draw[ipefat] (32.6,24.6)--(16.6,8.6);
\pwdisks{3}{24.6/16.6,16.6/8.6,32.6/8.6,32.6/16.6,40.6/16.6,48.6/8.6}}
\pwdeffig{20-1-1}{%
\useasboundingbox (0,0) rectangle (65.2,65.2);
\draw[ipefat] (24.6,24.6)--(8.6,24.6);
\draw[ipefat] (24.6,24.6)--(8.6,8.6);
\draw[ipefat] (24.6,24.6)--(24.6,8.6);
\draw[ipefat] (40.6,24.6)--(40.6,8.6);
\draw[ipefat] (40.6,24.6)--(56.6,8.6);
\draw[ipefat] (40.6,24.6)--(56.6,24.6);
\pwdisks{3}{48.6/24.6,56.6/24.6,48.6/16.6,56.6/8.6,40.6/8.6,40.6/16.6,24.6/16.6,16.6/16.6,8.6/24.6,16.6/24.6,8.6/8.6,24.6/8.6}
\path[draw=white,ipefat] (0.6,64.6)--(0.6,0.6)--(64.6,0.6)--(64.6,64.6)--cycle;
\path[draw=white,ipefat] (32.6,40.6)--(24.6,24.6)--(40.6,24.6)--(32.6,40.6);
\draw[ipefat] (32.6,40.6)--(32.6,48.6);
\draw[ipefat] (32.6,48.6)--(32.6,40.6);
\draw[ipefat] (32.6,40.6)--(40.6,24.6);
\draw[ipefat] (32.6,40.6)--(24.6,24.6);
\draw[ipefat] (24.6,24.6)--(40.6,24.6);
\pwdisks{3}{32.6/40.6,24.6/24.6,40.6/24.6}
\draw[ipefat] (32.6,48.6)--(56.6,56.6);
\pwdisks{3}{32.6/48.6,44.6/52.6,56.6/56.6}
\draw[ipefat] (32.6,48.6)--(8.6,56.6);
\pwdisks{3}{20.6/52.6,8.6/56.6}}
\pwdeffig{20-2-1}{%
\useasboundingbox (0,0) rectangle (61.2,65.2);
\path[draw=white,ipefat] (0.6,64.6)--(0.6,0.6)--(60.6,0.6)--(60.6,64.6)--cycle;
\pwdisks{3}{24.6/24.6}
\draw[ipefat] (24.6,24.6)--(12.6,32.6)--(24.6,40.6)--(36.6,32.6)--(24.6,24.6);
\pwdisks{3}{24.6/40.6,12.6/32.6}
\draw[ipefat] (24.6,40.6)--(24.6,24.6);
\pwdisks{3}{36.6/32.6}
\draw[ipefat] (36.6,32.6)--(52.6,48.6);
\draw[ipefat] (36.6,32.6)--(52.6,16.6);
\pwdisks{3}{52.6/48.6,44.6/40.6,44.6/24.6,52.6/16.6}
\draw[ipefat] (24.6,24.6)--(40.6,8.6);
\draw[ipefat] (24.6,24.6)--(24.6,8.6);
\draw[ipefat] (24.6,24.6)--(8.6,8.6);
\pwdisks{3}{16.6/16.6,8.6/8.6,24.6/8.6,24.6/16.6,32.6/16.6,40.6/8.6}
\draw[ipefat] (24.6,40.6)--(40.6,48.6);
\draw[ipefat] (24.6,40.6)--(8.6,48.6);
\pwdisks{3}{8.6/48.6,24.6/40.6,16.6/44.6,32.6/44.6,40.6/48.6}
\path[draw=white,ipefat] (24.6,56.6)--(24.6,40.6);
\pwdisks{3}{24.6/56.6}
\draw[ipefat] (24.6,56.6)--(24.6,40.6);
\pwdisks{3}{24.6/48.6}}
\pwdeffig{21-1-1}{%
\useasboundingbox (0,0) rectangle (65.2,65.2);
\draw[ipefat] (32.6,40.6)--(24.6,28.6)--(40.6,28.6)--(32.6,40.6);
\draw[ipefat] (32.6,40.6)--(32.6,56.6);
\draw[ipefat] (32.6,40.6)--(48.6,56.6);
\draw[ipefat] (40.6,28.6)--(56.6,28.6);
\draw[ipefat] (40.6,28.6)--(56.6,12.6);
\draw[ipefat] (40.6,28.6)--(40.6,12.6);
\draw[ipefat] (24.6,28.6)--(24.6,12.6);
\draw[ipefat] (24.6,28.6)--(8.6,28.6);
\draw[ipefat] (24.6,28.6)--(8.6,12.6);
\pwdisks{3}{24.6/28.6,8.6/28.6,16.6/28.6,8.6/12.6,24.6/12.6,32.6/40.6}
\draw[ipefat] (32.6,40.6)--(16.6,56.6);
\pwdisks{3}{16.6/56.6,24.6/48.6,32.6/56.6,32.6/48.6,40.6/48.6,48.6/56.6,56.6/28.6,56.6/12.6,40.6/12.6,40.6/20.6,40.6/28.6,48.6/28.6}
\path[draw=white,ipefat] (0.6,64.6)--(0.6,0.6)--(64.6,0.6)--(64.6,64.6)--cycle;
\pwdisks{3}{16.6/20.6,48.6/20.6,24.6/20.6}}
\pwdeffig{22-0-1}{%
\useasboundingbox (0,0) rectangle (65.2,65.2);
\draw[ipefat] (32.6,40.6)--(32.6,56.6);
\draw[ipefat] (32.6,40.6)--(48.6,56.6);
\draw[ipefat] (40.6,28.6)--(56.6,28.6);
\draw[ipefat] (40.6,28.6)--(56.6,12.6);
\draw[ipefat] (40.6,28.6)--(40.6,12.6);
\draw[ipefat] (24.6,28.6)--(24.6,12.6);
\draw[ipefat] (24.6,28.6)--(8.6,28.6);
\draw[ipefat] (24.6,28.6)--(8.6,12.6);
\pwdisks{3}{24.6/28.6,8.6/28.6,16.6/28.6,8.6/12.6,24.6/12.6,32.6/40.6}
\draw[ipefat] (32.6,40.6)--(16.6,56.6);
\pwdisks{3}{16.6/56.6,24.6/48.6,32.6/56.6,32.6/48.6,40.6/48.6,48.6/56.6,56.6/28.6,56.6/12.6,40.6/12.6,40.6/20.6,40.6/28.6,48.6/28.6}
\path[draw=white,ipefat] (0.6,64.6)--(0.6,0.6)--(64.6,0.6)--(64.6,64.6)--cycle;
\pwdisks{3}{16.6/20.6,48.6/20.6,32.6/32.6}
\draw[ipefat] (32.6,40.6)--(32.6,32.6);
\draw[ipefat] (32.6,32.6)--(24.6,28.6);
\draw[ipefat] (32.6,32.6)--(40.6,28.6);
\pwdisks{3}{24.6/20.6}}
\pwdeffig{22-0-2}{%
\useasboundingbox (0,0) rectangle (65.2,65.2);
\draw[ipefat] (40.6,28.6)--(56.6,28.6);
\draw[ipefat] (40.6,28.6)--(56.6,12.6);
\draw[ipefat] (40.6,28.6)--(40.6,12.6);
\draw[ipefat] (24.6,28.6)--(24.6,12.6);
\draw[ipefat] (24.6,28.6)--(8.6,28.6);
\draw[ipefat] (24.6,28.6)--(8.6,12.6);
\pwdisks{3}{24.6/28.6,8.6/28.6,16.6/28.6,8.6/12.6,24.6/12.6,32.6/40.6,56.6/28.6,56.6/12.6,40.6/12.6,40.6/20.6,40.6/28.6,48.6/28.6}
\path[draw=white,ipefat] (0.6,64.6)--(0.6,0.6)--(64.6,0.6)--(64.6,64.6)--cycle;
\pwdisks{3}{16.6/20.6,48.6/20.6,32.6/32.6}
\draw[ipefat] (32.6,40.6)--(32.6,32.6);
\draw[ipefat] (32.6,32.6)--(24.6,28.6);
\draw[ipefat] (32.6,32.6)--(40.6,28.6);
\draw[ipefat] (32.6,40.6)--(32.6,56.6);
\pwdisks{3}{32.6/48.6,32.6/56.6}
\draw[ipefat] (16.6,56.6)--(48.6,56.6);
\pwdisks{3}{16.6/56.6,24.6/56.6,40.6/56.6,48.6/56.6,24.6/20.6}}
\pwdeffig{22-0-3}{%
\useasboundingbox (0,0) rectangle (65.2,65.2);
\draw[ipefat] (40.6,28.6)--(56.6,28.6);
\draw[ipefat] (40.6,28.6)--(56.6,12.6);
\draw[ipefat] (40.6,28.6)--(40.6,12.6);
\draw[ipefat] (24.6,28.6)--(24.6,12.6);
\draw[ipefat] (24.6,28.6)--(8.6,28.6);
\draw[ipefat] (24.6,28.6)--(8.6,12.6);
\pwdisks{3}{24.6/28.6,8.6/28.6,16.6/28.6,8.6/12.6,24.6/12.6,32.6/40.6,56.6/28.6,56.6/12.6,40.6/12.6,40.6/20.6,40.6/28.6,48.6/28.6}
\path[draw=white,ipefat] (0.6,64.6)--(0.6,0.6)--(64.6,0.6)--(64.6,64.6)--cycle;
\pwdisks{3}{16.6/20.6,48.6/20.6,32.6/32.6}
\draw[ipefat] (32.6,40.6)--(32.6,32.6);
\draw[ipefat] (32.6,32.6)--(24.6,28.6);
\draw[ipefat] (32.6,32.6)--(40.6,28.6);
\pwdisks{3}{32.6/48.6}
\draw[ipefat] (32.6,48.6)--(32.6,40.6);
\draw[ipefat] (32.6,40.6)--(40.6,40.6);
\pwdisks{3}{40.6/40.6}
\draw[ipefat] (32.6,48.6)--(16.6,56.6);
\draw[ipefat] (32.6,48.6)--(48.6,56.6);
\pwdisks{3}{48.6/56.6,40.6/52.6,24.6/52.6,16.6/56.6,24.6/20.6}}
\pwdeffig{22-0-4}{%
\useasboundingbox (0,0) rectangle (65.2,65.2);
\path[draw=white,ipefat] (0.6,64.6)--(0.6,0.6)--(64.6,0.6)--(64.6,64.6)--cycle;
\draw[ipefat] (32.6,36.6)--(32.6,52.6);
\draw[ipefat] (32.6,36.6)--(48.6,52.6);
\pwdisks{3}{24.6/24.6,32.6/36.6}
\draw[ipefat] (32.6,36.6)--(16.6,52.6);
\pwdisks{3}{16.6/52.6,24.6/44.6,32.6/52.6,32.6/44.6,40.6/44.6,48.6/52.6,40.6/24.6,32.6/28.6}
\draw[ipefat] (32.6,36.6)--(32.6,28.6);
\draw[ipefat] (32.6,28.6)--(24.6,24.6);
\draw[ipefat] (32.6,28.6)--(40.6,24.6);
\draw[ipefat] (40.6,24.6)--(56.6,8.6);
\draw[ipefat] (56.6,8.6)--(56.6,24.6);
\draw[ipefat] (56.6,8.6)--(40.6,8.6);
\draw[ipefat] (24.6,24.6)--(8.6,8.6);
\draw[ipefat] (8.6,8.6)--(24.6,8.6);
\draw[ipefat] (8.6,8.6)--(8.6,24.6);
\pwdisks{3}{16.6/16.6,48.6/16.6,56.6/8.6,8.6/8.6,16.6/8.6,24.6/8.6,8.6/16.6,8.6/24.6,40.6/8.6,48.6/8.6,56.6/16.6,56.6/24.6}}
\pwdeffig{22-0-5}{%
\useasboundingbox (0,0) rectangle (65.2,65.2);
\path[draw=white,ipefat] (0.6,64.6)--(0.6,0.6)--(64.6,0.6)--(64.6,64.6)--cycle;
\draw[ipefat] (32.6,36.6)--(32.6,52.6);
\pwdisks{3}{24.6/24.6,32.6/36.6,40.6/24.6,32.6/28.6}
\draw[ipefat] (32.6,36.6)--(32.6,28.6);
\draw[ipefat] (32.6,28.6)--(24.6,24.6);
\draw[ipefat] (32.6,28.6)--(40.6,24.6);
\draw[ipefat] (40.6,24.6)--(56.6,8.6);
\draw[ipefat] (56.6,8.6)--(56.6,24.6);
\draw[ipefat] (56.6,8.6)--(40.6,8.6);
\draw[ipefat] (24.6,24.6)--(8.6,8.6);
\draw[ipefat] (8.6,8.6)--(24.6,8.6);
\draw[ipefat] (8.6,8.6)--(8.6,24.6);
\pwdisks{3}{16.6/16.6,48.6/16.6,56.6/8.6,8.6/8.6,16.6/8.6,24.6/8.6,8.6/16.6,8.6/24.6,40.6/8.6,48.6/8.6,56.6/16.6,56.6/24.6,32.6/44.6,32.6/52.6}
\draw[ipefat] (32.6,52.6)--(16.6,52.6);
\draw[ipefat] (32.6,52.6)--(48.6,52.6);
\pwdisks{3}{16.6/52.6,24.6/52.6,40.6/52.6,48.6/52.6}}
\pwdeffig{22-0-6}{%
\useasboundingbox (0,0) rectangle (65.2,65.2);
\path[draw=white,ipefat] (0.6,64.6)--(0.6,0.6)--(64.6,0.6)--(64.6,64.6)--cycle;
\pwdisks{3}{24.6/24.6,32.6/36.6,40.6/24.6,32.6/28.6}
\draw[ipefat] (32.6,36.6)--(32.6,28.6);
\draw[ipefat] (32.6,28.6)--(24.6,24.6);
\draw[ipefat] (32.6,28.6)--(40.6,24.6);
\draw[ipefat] (40.6,24.6)--(56.6,8.6);
\draw[ipefat] (56.6,8.6)--(56.6,24.6);
\draw[ipefat] (56.6,8.6)--(40.6,8.6);
\draw[ipefat] (24.6,24.6)--(8.6,8.6);
\draw[ipefat] (8.6,8.6)--(24.6,8.6);
\draw[ipefat] (8.6,8.6)--(8.6,24.6);
\pwdisks{3}{16.6/16.6,48.6/16.6,56.6/8.6,8.6/8.6,16.6/8.6,24.6/8.6,8.6/16.6,8.6/24.6,40.6/8.6,48.6/8.6,56.6/16.6,56.6/24.6,32.6/44.6,32.6/44.6}
\draw[ipefat] (32.6,44.6)--(32.6,36.6);
\draw[ipefat] (32.6,36.6)--(40.6,36.6);
\pwdisks{3}{40.6/36.6}
\draw[ipefat] (32.6,44.6)--(16.6,52.6);
\draw[ipefat] (32.6,44.6)--(48.6,52.6);
\pwdisks{3}{16.6/52.6,24.6/48.6,40.6/48.6,48.6/52.6}}
\pwdeffig{22-0-7}{%
\useasboundingbox (0,0) rectangle (65.2,65.2);
\draw[ipefat] (32.6,40.6)--(32.6,56.6);
\draw[ipefat] (32.6,40.6)--(48.6,56.6);
\pwdisks{3}{32.6/40.6}
\draw[ipefat] (32.6,40.6)--(16.6,56.6);
\pwdisks{3}{16.6/56.6,24.6/48.6,32.6/56.6,32.6/48.6,40.6/48.6,48.6/56.6}
\path[draw=white,ipefat] (0.6,64.6)--(0.6,0.6)--(64.6,0.6)--(64.6,64.6)--cycle;
\pwdisks{3}{32.6/32.6}
\draw[ipefat] (32.6,40.6)--(32.6,32.6);
\draw[ipefat] (32.6,32.6)--(24.6,28.6);
\draw[ipefat] (32.6,32.6)--(40.6,28.6);
\draw[ipefat] (24.6,28.6)--(16.6,20.6);
\draw[ipefat] (40.6,28.6)--(48.6,20.6);
\draw[ipefat] (40.6,28.6)--(48.6,32.6);
\draw[ipefat] (24.6,28.6)--(16.6,32.6);
\draw[ipefat] (48.6,20.6)--(60.6,8.6);
\pwdisks{3}{48.6/32.6,40.6/28.6,24.6/28.6,16.6/32.6,16.6/20.6,48.6/20.6,60.6/8.6}
\draw[ipefat] (48.6,20.6)--(36.6,8.6);
\draw[ipefat] (16.6,20.6)--(28.6,8.6);
\draw[ipefat] (16.6,20.6)--(4.6,8.6);
\pwdisks{3}{36.6/8.6,28.6/8.6,4.6/8.6,10.81/14.83,22.26/14.96,54.67/14.6,42.78/14.76}}
\pwdeffig{22-0-8}{%
\useasboundingbox (0,0) rectangle (65.2,65.2);
\path[draw=white,ipefat] (0.6,64.6)--(0.6,0.6)--(64.6,0.6)--(64.6,64.6)--cycle;
\pwdisks{3}{32.6/32.6}
\draw[ipefat] (32.6,40.6)--(32.6,32.6);
\draw[ipefat] (32.6,32.6)--(24.6,28.6);
\draw[ipefat] (32.6,32.6)--(40.6,28.6);
\draw[ipefat] (24.6,28.6)--(16.6,20.6);
\draw[ipefat] (40.6,28.6)--(48.6,20.6);
\draw[ipefat] (40.6,28.6)--(48.6,32.6);
\draw[ipefat] (24.6,28.6)--(16.6,32.6);
\draw[ipefat] (48.6,20.6)--(60.6,8.6);
\pwdisks{3}{48.6/32.6,40.6/28.6,24.6/28.6,16.6/32.6,16.6/20.6,48.6/20.6,60.6/8.6}
\draw[ipefat] (48.6,20.6)--(36.6,8.6);
\draw[ipefat] (16.6,20.6)--(28.6,8.6);
\draw[ipefat] (16.6,20.6)--(4.6,8.6);
\pwdisks{3}{36.6/8.6,28.6/8.6,4.6/8.6,10.81/14.83,22.26/14.96,54.67/14.6,42.78/14.76,32.6/40.6}
\draw[ipefat] (32.6,40.6)--(32.6,56.6);
\pwdisks{3}{32.6/48.6,32.6/56.6}
\draw[ipefat] (16.6,56.6)--(48.6,56.6);
\pwdisks{3}{16.6/56.6,24.6/56.6,40.6/56.6,48.6/56.6}}
\pwdeffig{22-0-9}{%
\useasboundingbox (0,0) rectangle (65.2,65.2);
\path[draw=white,ipefat] (0.6,64.6)--(0.6,0.6)--(64.6,0.6)--(64.6,64.6)--cycle;
\pwdisks{3}{32.6/32.6}
\draw[ipefat] (32.6,40.6)--(32.6,32.6);
\draw[ipefat] (32.6,32.6)--(24.6,28.6);
\draw[ipefat] (32.6,32.6)--(40.6,28.6);
\draw[ipefat] (24.6,28.6)--(16.6,20.6);
\draw[ipefat] (40.6,28.6)--(48.6,20.6);
\draw[ipefat] (40.6,28.6)--(48.6,32.6);
\draw[ipefat] (24.6,28.6)--(16.6,32.6);
\draw[ipefat] (48.6,20.6)--(60.6,8.6);
\pwdisks{3}{48.6/32.6,40.6/28.6,24.6/28.6,16.6/32.6,16.6/20.6,48.6/20.6,60.6/8.6}
\draw[ipefat] (48.6,20.6)--(36.6,8.6);
\draw[ipefat] (16.6,20.6)--(28.6,8.6);
\draw[ipefat] (16.6,20.6)--(4.6,8.6);
\pwdisks{3}{36.6/8.6,28.6/8.6,4.6/8.6,10.81/14.83,22.26/14.96,54.67/14.6,42.78/14.76,32.6/40.6,32.6/40.6,32.6/48.6,32.6/48.6}
\draw[ipefat] (32.6,48.6)--(32.6,40.6);
\draw[ipefat] (32.6,40.6)--(40.6,40.6);
\pwdisks{3}{40.6/40.6}
\draw[ipefat] (32.6,48.6)--(16.6,56.6);
\draw[ipefat] (32.6,48.6)--(48.6,56.6);
\pwdisks{3}{16.6/56.6,24.6/52.6,40.6/52.6,48.6/56.6}}
\pwdeffig{22-0-10}{%
\useasboundingbox (0,0) rectangle (65.2,65.2);
\path[draw=white,ipefat] (0.6,64.6)--(0.6,0.6)--(64.6,0.6)--(64.6,64.6)--cycle;
\draw[ipefat] (32.6,32.6)--(32.6,56.6);
\draw[ipefat] (16.6,56.6)--(48.6,56.6);
\draw[ipefat] (32.6,32.6)--(24.6,28.6);
\draw[ipefat] (24.6,28.6)--(8.6,28.6);
\draw[ipefat] (24.6,28.6)--(8.6,12.6);
\draw[ipefat] (24.6,28.6)--(24.6,12.6);
\draw[ipefat] (32.6,32.6)--(40.6,28.6);
\draw[ipefat] (40.6,28.6)--(48.6,32.6);
\draw[ipefat] (40.6,28.6)--(48.6,20.6)--(60.6,8.6);
\draw[ipefat] (48.6,20.6)--(36.6,8.6);
\pwdisks{3}{32.6/32.6,32.6/40.6,32.6/48.6,32.6/56.6,24.6/56.6,16.6/56.6,40.6/56.6,48.6/56.6,24.6/28.6,16.6/28.6,8.6/28.6,16.6/20.6,8.6/12.6,24.6/20.6,24.6/12.6,40.6/28.6,48.6/32.6,48.6/20.6,54.6/14.6,60.6/8.6,42.6/14.6,36.6/8.6}}
\pwdeffig{bulbenha}{%
\useasboundingbox (0,0) rectangle (170.91,80.77);
\path[draw=ipedarkorange,fill=pwAttach,fill opacity=0.5] (60.62,42.23)..controls(39.57,61.94)and(25.08,64.61)..(16.14,64.4)..controls(7.21,64.19)and(3.83,61.09)..(2.05,56.65)..controls(0.26,52.22)and(0.07,46.44)..(2.55,37.24)..controls(5.04,28.04)and(10.2,15.42)..(14.19,8.57)..controls(18.17,1.73)and(20.98,0.67)..(24.82,0.7)..controls(28.65,0.73)and(33.51,1.85)..(60.28,42.12);
\path[draw=pwFlap,ipeheavier] (60.51,42.4)..controls(72.43,65.67)and(61.86,68.23)..(58.21,63.18)..controls(54.56,58.12)and(57.82,45.45)..(60.51,42.4);
\path[draw=black,ipeheavier,fill=ipelightgray,fill opacity=0.75] (64.69,45.67)..controls(58.63,41.66)and(58.61,41.71)..(66.66,39.1)..controls(74.71,36.49)and(90.82,31.23)..(106.87,31.12)..controls(122.91,31.02)and(138.89,36.07)..(146.86,38.61)..controls(154.82,41.15)and(154.78,41.19)..(149.77,45.26)..controls(144.76,49.32)and(134.78,57.42)..(124.81,61.52)..controls(114.84,65.61)and(104.88,65.71)..(93.86,61.73)..controls(82.83,57.75)and(70.74,49.68)..(64.69,45.67)--cycle;
\path[draw=pwFlap,ipeheavier] (79.17,54.69)..controls(58.89,80.2)and(67.27,82.27)..(73.23,78.29)..controls(79.18,74.31)and(82.7,64.29)..(79.27,55.27);
\path[draw=pwFlap,ipeheavier] (135.1,35.38)..controls(135.43,16.83)and(142.2,18.44)..(145.58,20.73)..controls(148.96,23.02)and(148.96,25.99)..(135.06,35.31);
\pwdisks{1.8}{135.24/35.36,79.21/54.9}
\node[ipel,font=\small] at (98.42,45.05) {$\overline{B}_{1}$};
\path[draw=black,ipeheavier,fill=ipelightgray,fill opacity=0.75] (6.22,45.53)..controls(7.79,41.6)and(13.36,37.26)..(23.25,36.51)..controls(33.14,35.76)and(47.36,38.61)..(54.45,40.06)..controls(61.54,41.5)and(61.5,41.54)..(57.28,44.15)..controls(53.06,46.76)and(44.67,51.95)..(36.01,54.43)..controls(27.35,56.92)and(18.42,56.7)..(12.74,54.84)..controls(7.07,52.98)and(4.65,49.46)..(6.22,45.53)--cycle;
\path[draw=black,fill=black] (60.24,39.98)..controls(60.95,39.98)and(61.62,40.36)..(61.98,40.97)..controls(62.33,41.59)and(62.33,42.34)..(61.98,42.96)..controls(61.62,43.57)and(60.95,43.95)..(60.24,43.95);
\path[draw=black,fill=black] (60.29,43.94)..controls(59.57,43.95)and(58.91,43.58)..(58.54,42.97)..controls(58.18,42.35)and(58.17,41.6)..(58.53,40.98)..controls(58.88,40.37)and(59.54,39.98)..(60.26,39.98);
\path[draw=pwFlap,ipeheavier] (26.77,36.01)..controls(39.59,20.9)and(46.22,24.3)..(47.42,27.26)..controls(48.62,30.21)and(44.37,32.72)..(26.72,35.94);
\draw (153.01,41.82)--(161.01,49.82)--(169.01,49.82);
\draw (153.01,41.82)--(169.01,41.82);
\draw (153.01,41.82)--(161.01,33.82)--(169.01,33.82);
\pwdisks{1.2}{161.01/49.82,169.01/49.82,169.01/41.82,169.01/33.82,161.01/33.82,161.01/41.82}
\path[draw=pwGadget] (26.72,4.41)--(18.72,20.41);
\path[draw=pwGadget] (26.72,4.41)--(34.72,20.41);
\path[draw=pwGadget] (34.72,20.41)--(18.72,20.41);
\path[draw=pwGadget] (18.72,20.41)--(26.72,36.41);
\path[draw=pwGadget] (26.72,36.41)--(34.72,20.41);
\pwdisks[pwGadget]{1.2}{34.72/20.41,18.72/20.41,26.68/4.66}
\node[pwmark] at (26.74,36.25) {};\node[pwmark] at (153.23,41.74) {};
\node[ipel,font=\small] at (55.69,30.52) {$x$};
\node[ipel,font=\small] at (149.29,31.81) {$y$};
\node[ipel,font=\small] at (12.56,43.53) {$\overline{B}$};
\node[ipel,font=\small] at (24.34,39.46) {$t$};
\node[ipel,font=\small] at (8.98,26.32) {$A$};}
\pwdeffig{bulbestemex}{%
\useasboundingbox (0,0) rectangle (175.53,75.96);
\path[fill=pwAttach,fill opacity=0.5] (131.37,46.06)..controls(133.02,48.06)and(136.28,52.06)..(138.44,54.48)..controls(140.6,56.9)and(141.67,57.74)..(143.02,58.15)..controls(144.37,58.55)and(146.02,58.52)..(146.17,61.86)..controls(146.32,65.21)and(144.97,71.92)..(151.97,69.94)..controls(158.98,67.95)and(174.33,57.25)..(174.83,45.83)..controls(175.33,34.41)and(160.97,22.26)..(151.44,16.9)..controls(141.91,11.54)and(137.22,12.98)..(135.27,15.85)..controls(133.32,18.71)and(134.13,23.01)..(133.65,27.95)..controls(133.17,32.89)and(131.4,38.48)..(130.54,41.27)..controls(129.68,44.06)and(129.72,44.06)..(131.37,46.06)--cycle;
\path[fill=pwAttach,fill opacity=0.5] (50.01,44.12)..controls(50.01,44.12)and(50.01,44.12)..(48.61,46.36)..controls(47.21,48.61)and(44.41,53.1)..(41.63,57.06)..controls(38.85,61.03)and(36.09,64.48)..(31.36,66.61)..controls(26.64,68.74)and(19.95,69.56)..(13.31,61.78)..controls(6.67,53.99)and(0.09,37.59)..(0.7,24.44)..controls(1.31,11.3)and(9.1,1.4)..(15.79,2.4)..controls(22.47,3.4)and(28.03,15.29)..(32.79,22.74)..controls(37.55,30.2)and(41.5,33.21)..(44.24,36.03)..controls(46.97,38.86)and(48.49,41.49)..(49.25,42.8)..controls(50.01,44.12)and(50.01,44.12)..(50.01,44.12)--cycle;
\path[fill=ipelightgray] (50.82,45.34)..controls(51.81,46.65)and(53.79,49.27)..(54.88,50.75)..controls(55.98,52.23)and(56.19,52.56)..(55.98,53.44)..controls(55.77,54.32)and(55.14,55.74)..(54.97,57.03)..controls(54.8,58.33)and(55.08,59.5)..(56.47,61.06)..controls(57.86,62.62)and(60.36,64.56)..(64.69,66.69)..controls(69.02,68.81)and(75.18,71.12)..(81.48,72.82)..controls(87.78,74.53)and(94.2,75.63)..(98.46,75.26)..controls(102.72,74.89)and(104.81,73.05)..(105.78,70.75)..controls(106.74,68.44)and(106.57,65.67)..(107.29,63.72)..controls(108.01,61.77)and(109.61,60.63)..(111.81,59.47)..controls(114.01,58.31)and(116.81,57.13)..(119.07,55.62)..controls(121.34,54.11)and(123.07,52.28)..(124.74,50.26)..controls(126.42,48.23)and(128.04,46.03)..(128.83,44.9)..controls(129.61,43.77)and(129.55,43.72)..(129.56,42.45)..controls(129.57,41.19)and(129.64,38.7)..(129.77,35.41)..controls(129.9,32.12)and(130.1,28.04)..(131.8,22.6)..controls(133.51,17.16)and(136.71,10.37)..(135.58,7)..controls(134.44,3.62)and(128.95,3.65)..(122.03,5.25)..controls(115.11,6.85)and(106.74,10.02)..(98.89,11.47)..controls(91.03,12.92)and(83.69,12.65)..(77.75,12.64)..controls(71.82,12.63)and(67.29,12.87)..(62.64,11)..controls(57.99,9.13)and(53.22,5.15)..(48.46,2.81)..controls(43.71,0.47)and(38.96,-0.22)..(36.16,2.05)..controls(33.36,4.33)and(32.51,9.57)..(35.05,15.39)..controls(37.58,21.2)and(43.51,27.58)..(46.54,32.45)..controls(49.57,37.32)and(49.7,40.67)..(49.76,42.34)..controls(49.83,44.02)and(49.83,44.03)..(50.82,45.34)--cycle;
\path[fill=pwStemPole,fill opacity=0.6] (130.59,45.32)..controls(131.5,46.64)and(133.32,49.29)..(134.5,51.34)..controls(135.68,53.39)and(136.23,54.84)..(137.7,55.84)..controls(139.17,56.84)and(141.56,57.38)..(142.83,59.47)..controls(144.09,61.55)and(144.22,65.17)..(142.96,67.5)..controls(141.69,69.84)and(139.02,70.89)..(135.95,72.05)..controls(132.89,73.21)and(129.43,74.48)..(127.07,74.54)..controls(124.72,74.59)and(123.46,73.43)..(121.07,72.37)..controls(118.67,71.31)and(115.13,70.35)..(113.03,68.56)..controls(110.93,66.77)and(110.27,64.14)..(110.8,62.2)..controls(111.33,60.26)and(113.06,59.01)..(115,58.2)..controls(116.94,57.39)and(119.08,57.02)..(121.56,54.73)..controls(124.04,52.43)and(126.86,48.22)..(128.27,46.11)..controls(129.68,44)and(129.68,44)..(130.59,45.32)--cycle;
\path[fill=pwStemPole,fill opacity=0.6] (49.74,44.12)..controls(49.85,44.22)and(49.82,44.21)..(49.48,45.24)..controls(49.13,46.27)and(48.47,48.35)..(46.97,51.08)..controls(45.46,53.8)and(43.1,57.17)..(41.7,59.95)..controls(40.3,62.74)and(39.86,64.94)..(39.92,66.59)..controls(39.98,68.23)and(40.55,69.31)..(42.8,69.96)..controls(45.06,70.62)and(49,70.84)..(52.04,70.62)..controls(55.08,70.41)and(57.22,69.75)..(57.05,67.33)..controls(56.87,64.9)and(54.38,60.71)..(53.61,57.85)..controls(52.84,54.99)and(53.78,53.46)..(53.56,51.72)..controls(53.34,49.99)and(51.95,48.05)..(50.04,43.86);
\path[fill=pwStemOther,fill opacity=0.3] (16.06,42.65)..controls(14.92,48.57)and(13.56,49.55)..(12.43,50.04)..controls(11.31,50.53)and(10.4,50.55)..(9.57,49.7)..controls(8.74,48.85)and(7.97,47.15)..(7.54,45.56)..controls(7.11,43.96)and(7.02,42.48)..(7.82,41.28)..controls(8.63,40.07)and(10.33,39.16)..(11.8,38.91)..controls(13.26,38.67)and(14.49,39.1)..(15.98,42.5);
\path[fill=pwStemOther,fill opacity=0.3] (24.81,55.65)..controls(28.98,63.09)and(28.49,64.16)..(27.12,64.54)..controls(25.76,64.92)and(23.51,64.6)..(21.64,63.81)..controls(19.77,63.03)and(18.27,61.78)..(18.04,60.27)..controls(17.82,58.75)and(18.87,56.98)..(24.82,55.5);
\path[fill=pwStemOther,fill opacity=0.3] (77.98,59.52)..controls(79.9,63.74)and(80.38,65.74)..(79.43,66.74)..controls(78.49,67.74)and(76.11,67.73)..(74.7,67.38)..controls(73.29,67.02)and(72.85,66.32)..(72.16,65.17)..controls(71.46,64.01)and(70.52,62.42)..(77.88,59.42);
\path[fill=pwStemOther,fill opacity=0.3] (62.24,32.45)..controls(68.75,27.58)and(65.79,25.52)..(64.02,23.54)..controls(62.26,21.55)and(61.69,19.64)..(59.44,16.23)..controls(57.19,12.82)and(53.27,7.9)..(50.12,5.85)..controls(46.97,3.8)and(44.59,4.62)..(42.51,5.86)..controls(40.43,7.11)and(38.64,8.77)..(37.71,10.62)..controls(36.78,12.46)and(36.72,14.48)..(38.45,16.76)..controls(40.18,19.05)and(43.71,21.6)..(47.05,25.04)..controls(50.39,28.48)and(53.54,32.82)..(61.36,32.79);
\path[fill=pwStemOther,fill opacity=0.3] (81.52,29.11)..controls(87.43,26.15)and(88.94,24.41)..(89.63,23.09)..controls(90.33,21.78)and(90.21,20.89)..(89.19,20.13)..controls(88.17,19.37)and(86.23,18.73)..(84.06,18.52)..controls(81.88,18.31)and(79.46,18.52)..(77.48,18.88)..controls(75.49,19.24)and(73.94,19.75)..(73.02,20.57)..controls(72.1,21.38)and(71.83,22.49)..(71.91,23.5)..controls(71.99,24.51)and(72.44,25.4)..(73.32,25.94)..controls(74.2,26.48)and(75.51,26.66)..(81.72,28.92);
\path[fill=pwStemOther,fill opacity=0.3] (119.06,34.04)..controls(113.61,29.38)and(112.97,28.44)..(113.17,26.74)..controls(113.36,25.03)and(114.39,22.56)..(115.88,19.83)..controls(117.38,17.09)and(119.35,14.09)..(121.14,12.15)..controls(122.94,10.21)and(124.56,9.34)..(126.26,8.91)..controls(127.97,8.48)and(129.76,8.49)..(131.01,8.9)..controls(132.25,9.32)and(132.95,10.12)..(133.18,11.16)..controls(133.41,12.2)and(133.16,13.47)..(132.14,15.85)..controls(131.13,18.23)and(129.34,21.72)..(128.57,26.12)..controls(127.81,30.51)and(128.06,35.8)..(127.23,37.43)..controls(126.41,39.06)and(124.5,37.04)..(119.13,34.3);
\path[fill=pwStemOther,fill opacity=0.3] (144.13,33.31)..controls(150.87,30.43)and(151.42,27.43)..(150.29,25.56)..controls(149.17,23.7)and(146.38,22.97)..(145.29,21.39)..controls(144.19,19.81)and(144.79,17.37)..(143.06,16.44)..controls(141.33,15.52)and(137.27,16.1)..(135.53,17.27)..controls(133.8,18.43)and(134.38,20.18)..(135.22,22.81)..controls(136.06,25.44)and(137.15,28.95)..(143.73,33.29);
\path[fill=pwStemOther,fill opacity=0.3] (154.79,34.26)..controls(151.84,26.51)and(152.36,25.27)..(153.41,24.82)..controls(154.46,24.38)and(156.03,24.74)..(156.81,25.62)..controls(157.59,26.51)and(157.57,27.92)..(155.01,34.45);
\path[fill=pwStemOther,fill opacity=0.3] (163.27,44.17)..controls(170.82,47.84)and(171.99,46.92)..(172.55,45.72)..controls(173.1,44.51)and(173.03,43.02)..(172.01,41.91)..controls(170.98,40.8)and(169.01,40.07)..(163.16,43.58);
\path[fill=pwStemOther,fill opacity=0.3] (155.83,52.7)..controls(151.51,57.66)and(151.51,58.53)..(151.75,59.31)..controls(152,60.09)and(152.49,60.78)..(153.55,61.15)..controls(154.62,61.52)and(156.26,61.56)..(157.29,61.31)..controls(158.31,61.06)and(158.72,60.52)..(158.82,59.06)..controls(158.93,57.61)and(158.73,55.24)..(155.89,52.47);
\path[fill=pwStemOther,fill opacity=0.3] (148.48,55.67)..controls(153.62,63.21)and(153.29,63.8)..(152.32,64.18)..controls(151.35,64.56)and(149.73,64.72)..(148.47,64.49)..controls(147.21,64.25)and(146.3,63.62)..(148.29,55.58);
\path[fill=pwStemOther,fill opacity=0.3] (89.77,59.82)..controls(97.47,63.57)and(97.67,65.7)..(96.71,67.18)..controls(95.75,68.66)and(93.63,69.49)..(91.19,69.73)..controls(88.74,69.96)and(85.97,69.6)..(84.36,68.78)..controls(82.75,67.96)and(82.31,66.68)..(82.39,65.25)..controls(82.48,63.83)and(83.08,62.25)..(89.52,59.57);
\path[fill=pwStemOther,fill opacity=0.3] (30.77,35.01)..controls(34.12,32.23)and(32.74,29.12)..(31.06,26.47)..controls(29.39,23.82)and(27.42,21.62)..(25.36,18.87)..controls(23.3,16.12)and(21.16,12.83)..(18.71,10.93)..controls(16.26,9.03)and(13.51,8.51)..(11.23,9.09)..controls(8.96,9.66)and(7.17,11.33)..(6.62,13.52)..controls(6.07,15.7)and(6.76,18.41)..(9.05,21.72)..controls(11.35,25.04)and(15.25,28.97)..(17.56,31.52)..controls(19.88,34.06)and(20.6,35.22)..(29.89,35.35);
\path[fill=pwStemOther,fill opacity=0.3] (57.9,51.3)..controls(61.26,56.08)and(60.85,57.74)..(60.04,58.6)..controls(59.23,59.46)and(58.03,59.54)..(57.31,58.85)..controls(56.58,58.16)and(56.34,56.7)..(57.79,51.2);
\path[fill=pwStemOther,fill opacity=0.3] (101.9,28.82)..controls(105.22,24.18)and(105.25,22.05)..(105.11,20.74)..controls(104.97,19.44)and(104.65,18.97)..(103.8,18.8)..controls(102.94,18.63)and(101.55,18.77)..(100.57,18.96)..controls(99.58,19.14)and(99,19.38)..(98.79,20.53)..controls(98.57,21.69)and(98.72,23.76)..(101.99,28.74);
\path[fill=pwStemOther,fill opacity=0.3] (41.4,37.6)..controls(36.2,37)and(36.6,31.4)..(39.4,31.6)..controls(42.4,31.8)and(42.8,35.2)..(41.4,37.6);
\path[fill=pwStemOther,fill opacity=0.3] (137.7,34.6)..controls(134.2,32.6)and(134,28.2)..(136.9,28.2)..controls(139.8,28.2)and(139.6,32.2)..(137.7,34.6);
\path[draw=black] (21.42,59.97)--(24.62,55.88);
\path[draw=black] (24.67,55.9)--(24.53,61.22);
\pwdisks{1.2}{24.54/61.15,21.46/59.91}
\path[draw=ipedarkorange,fill=ipedarkorange,fill opacity=0.3] (47.63,46.49)..controls(45.42,48.82)and(41.04,53.49)..(36.69,55.7)..controls(32.34,57.9)and(28.02,57.64)..(24.34,55.4)..controls(20.66,53.16)and(17.64,48.95)..(16.55,45.62)..controls(15.46,42.3)and(16.31,39.86)..(20.07,37.87)..controls(23.82,35.89)and(30.48,34.36)..(35.97,35.38)..controls(41.47,36.4)and(45.8,39.97)..(47.92,41.85)..controls(50.05,43.74)and(49.97,43.95)..(49.92,44.05)..controls(49.86,44.15)and(49.83,44.15)..(47.63,46.49)--cycle;
\draw[fill=pwBulbBlock,fill opacity=0.3] (52.47,46.55)..controls(55.14,49.22)and(60.47,54.55)..(68.47,57.22)..controls(76.47,59.89)and(87.14,59.89)..(95.14,59.89)..controls(103.14,59.89)and(108.47,59.89)..(113.81,57.22)..controls(119.14,54.55)and(124.47,49.22)..(127.14,46.55)..controls(129.81,43.89)and(129.81,43.89)..(127.14,41.22)..controls(124.47,38.55)and(119.14,33.22)..(111.14,30.55)..controls(103.14,27.89)and(92.47,27.89)..(83.14,28.55)..controls(73.81,29.22)and(65.81,30.55)..(60.47,33.22)..controls(55.14,35.89)and(52.47,39.89)..(51.14,41.89)..controls(49.81,43.89)and(49.81,43.89)..(52.47,46.55)--cycle;
\draw (57.73,51.46)--(61.7,32.61);
\draw (66.61,56.53)--(67.16,30.93);
\draw (67.16,30.93)--(73.86,43.94)--(66.59,56.68);
\draw (67.2,31.09)--(79.61,44.07)--(77.85,59.03);
\draw (67.05,30.95)--(85.97,44.12)--(78.1,59.02);
\draw (89.71,60.16)--(89.91,43.92)--(81.75,28.93);
\draw (93.77,59.89)--(93.83,44.06)--(89.97,28.51);
\draw (93.76,60.06)--(97.51,43.85)--(101.75,29.02);
\draw (93.78,60.19)--(109.1,30.2);
\draw (104.36,59.95)--(110.9,45.35)--(109.14,30.23);
\draw (117.17,55.37)--(118.52,34.43);
\draw (117.02,54.93)--(113.19,31.36);
\pwdisks{1.2}{66.59/56.44,104.52/59.66,89.92/28.25,109.14/30.02,113.11/31.31}
\path[draw=black] (61.67,32.77)--(41.77,11.9);
\path[draw=black] (46.59,17.01)--(46.29,10.97);
\path[draw=black] (46.46,16.85)--(52.26,17.19);
\path[draw=black] (53.43,23.94)--(54.67,19.58);
\path[draw=black] (53.66,24.17)--(56.54,21.87);
\path[draw=black] (53.72,24.25)--(58.29,24.1);
\path[draw=black] (46.61,16.8)--(52.54,14.2);
\path[draw=black] (46.69,16.84)--(50.27,11.65);
\path[draw=black] (57.88,51.32)--(58.66,57.02);
\path[draw=black] (74.67,63.4)--(77.87,59.32);
\path[draw=black] (77.92,59.34)--(77.78,64.66);
\path[draw=black] (89.65,60.12)--(84.94,64.17);
\path[draw=black] (87.71,65.97)--(89.54,60.26);
\path[draw=black] (89.65,60.43)--(90.89,65.99);
\path[draw=black] (89.47,59.86)--(93.32,65.47);
\path[draw=black] (118.8,34.12)--(129.74,11.92);
\path[draw=black] (127.01,17.14)--(123.87,12.71);
\path[draw=black] (126.96,17.32)--(122.13,15.13);
\path[draw=black] (127.02,17.47)--(120.93,18);
\path[draw=black] (123.75,24.04)--(119.18,21.25);
\path[draw=black] (123.76,24)--(117.72,24.63);
\path[draw=black] (121.27,28.9)--(116.16,27.98);
\pwdisks{1.2}{53.55/24.22,46.66/16.74,121.37/28.97,123.88/23.99,127.07/17.35,123.94/12.92,122.32/15.23,120.97/18.11,129.63/11.99,119.36/21.35,117.87/24.64,116.25/27.98,93.34/65.31,90.71/66.01,87.66/65.95,84.88/64.17,77.79/64.59,74.71/63.35,58.13/24.13,56.58/21.86,54.69/19.58,52.24/17.18,52.54/14.26,50.29/11.66,41.8/12.02}
\path[draw=black] (81.79,28.74)--(75.3,22.58);
\path[draw=black] (81.63,28.68)--(78.57,21.95);
\path[draw=black] (81.75,28.79)--(81.49,21.67)--(81.74,28.86)--(84.09,22.06)--(83.88,22.23);
\path[draw=black] (81.99,28.67)--(86.8,22.57);
\pwdisks{1.2}{75.44/22.63,78.6/22.07,81.52/21.69,84.12/21.99,86.8/22.61}
\path[draw=black] (101.84,28.69)--(101.82,21.79);
\pwdisks{1.2}{101.82/22.04}
\pwdisks{1.2}{118.66/34.13,73.87/43.88,79.62/44.12,85.96/44.13,90.05/44.06,93.83/44.15,110.84/45.15,101.43/44.82,117.76/43.22,116.91/54.96,77.89/59.09,89.69/59.85,93.89/60.02,67.09/30.93,81.79/28.75}
\pwdisks{1.2}{46.24/10.68}
\path[draw=ipedarkorange,fill=ipedarkorange,fill opacity=0.3] (129.65,44.03)..controls(129.68,44.03)and(129.76,44.02)..(131.07,45.28)..controls(132.38,46.55)and(134.93,49.09)..(137.05,51.22)..controls(139.16,53.36)and(140.84,55.09)..(143.06,55.84)..controls(145.28,56.59)and(148.06,56.36)..(151.07,55.06)..controls(154.09,53.76)and(157.35,51.39)..(159.7,49.03)..controls(162.06,46.66)and(163.51,44.3)..(163.15,41.8)..controls(162.79,39.3)and(160.62,36.67)..(156.35,35.16)..controls(152.08,33.64)and(145.72,33.25)..(142.14,33.22)..controls(138.55,33.18)and(137.76,33.5)..(136.13,35.36)..controls(134.51,37.22)and(132.06,40.63)..(130.84,42.34)..controls(129.61,44.04)and(129.61,44.04)..(129.65,44.03)--cycle;
\path[draw=black] (153.66,58.83)--(155.49,53.13);
\path[draw=black] (155.6,53.3)--(156.84,58.86);
\pwdisks{1.2}{156.66/58.87,153.61/58.82}
\path[draw=black] (148.47,56.38)--(149.71,61.94);
\pwdisks{1.2}{149.53/61.95}
\pwdisks[ipedarkorange]{1.2}{148.51/55.8}
\path[draw=black] (143.78,32.88)--(140.71,26.15);
\path[draw=black] (143.9,32.99)--(143.64,25.87)--(143.89,33.06)--(146.24,26.26)--(146.03,26.43);
\path[draw=black] (144.14,32.88)--(148.95,26.77);
\path[draw=black] (154.74,34.22)--(154.72,27.32);
\pwdisks{1.2}{154.72/27.57}
\path[draw=black] (163.42,43.84)--(170.15,43.77);
\pwdisks{1.2}{170.02/43.71}
\path[draw=ipedarkorange] (129.72,44.01)--(143.48,47.09)--(142.43,55.62);
\path[draw=ipedarkorange] (130.18,44)--(148.25,44.44)--(142.37,55.94);
\path[draw=ipedarkorange] (129.67,44.09)--(148.51,40.51)--(163.14,43.47);
\path[draw=ipedarkorange] (130.02,44.12)--(154.85,34.45);
\pwdisks[ipedarkorange]{1.2}{154.65/34.29,147.93/44.52,148.61/40.55,143.49/46.98,163.2/43.66,142.52/55.69}
\path[draw=ipedarkorange] (49.59,44.04)--(24.87,55.58);
\path[draw=ipedarkorange] (49.41,44.2)--(18.08,48.85);
\path[draw=ipedarkorange] (49.33,44.17)--(30.53,42.72)--(18.08,48.91);
\path[draw=ipedarkorange] (17.94,48.96)--(31.38,49.83)--(50.25,43.91);
\path[draw=ipedarkorange] (49.77,44)--(19.93,37.77);
\path[draw=ipedarkorange] (50,44.15)--(29.46,35.19);
\path[draw=black] (41.21,37.14)--(39.5,33.8);
\path[draw=black] (137.69,34.11)--(137,30.4);
\pwdisks{1.2}{39.5/33.8,137/30.4}
\pwdisks[ipedarkorange]{1.2}{36.79/55.65,18.17/48.99,20.13/37.81,41.21/37.14,31.25/49.89,30.5/42.91}
\path[draw=black] (29.77,35.36)--(9.86,14.49);
\path[draw=black] (14.68,19.61)--(14.38,13.57);
\path[draw=black] (14.7,19.4)--(20.63,16.8);
\path[draw=black] (14.78,19.43)--(18.36,14.25);
\pwdisks{1.2}{14.75/19.34,20.63/16.86,18.38/14.25,9.9/14.62,14.34/13.28}
\path[draw=black] (26.06,31.16)--(27.29,26.79);
\path[draw=black] (26.28,31.39)--(29.16,29.09);
\path[draw=black] (26.35,31.46)--(30.91,31.32);
\pwdisks{1.2}{26.17/31.44,30.76/31.35,29.21/29.08,27.31/26.79}
\path[draw=black] (20.74,25.52)--(23.62,23.22);
\pwdisks{1.2}{20.62/25.57,23.66/23.21}
\path[draw=black] (11.69,46.19)..controls(14.61,43.82)and(16.09,42.6)..(16.14,42.52);
\path[draw=black] (15.91,42.7)--(10.53,42.32);
\pwdisks{1.2}{11.69/46.15,10.43/42.38}
\pwdisks[ipedarkorange]{1.2}{43.3/50.99}
\path[draw=black,fill=black] (49.89,43.87)--(47.94,68.5);
\path[draw=black,fill=black] (49.18,54.21)--(52.93,60.91);
\path[draw=black,fill=black] (49.11,54.45)--(44.23,59.72);
\path[draw=black,fill=black] (48.33,63.49)--(43.52,66.54);
\path[draw=black,fill=black] (48.44,63.85)--(52.3,68.8);
\path[draw=black,fill=black] (48.4,63.77)--(53.71,65.19);
\pwdisks{1.2}{49.09/54.64,52.76/60.95,44.23/59.78,48.26/63.67,53.67/65.15,52.21/68.77,48.01/68.37,43.6/66.35}
\pwdisks[ipedarkorange]{1.2}{137.69/34.11}
\path[draw=black,fill=black] (129.69,43.96)--(138.07,67.52);
\path[draw=black,fill=black] (129.72,44.07)--(117.55,67.81);
\path[draw=black,fill=black] (129.77,44.07)--(129.24,52.86);
\path[draw=black,fill=black] (136.21,61.96)--(132.62,67.82);
\path[draw=black,fill=black] (136.22,62.01)--(141.39,64.6);
\path[draw=black,fill=black] (134.4,56.68)--(139.54,59)--(139.37,59.29);
\path[draw=black,fill=black] (134.31,56.84)--(131.67,62.72);
\path[draw=black,fill=black] (134.48,56.91)--(128.55,57.72);
\path[draw=black,fill=black] (124.78,54.1)--(126.17,63.85);
\path[draw=black,fill=black] (121.67,60.18)--(114.1,63.91);
\path[draw=black,fill=black] (121.09,60.25)--(115.31,59.82);
\path[draw=black,fill=black] (119.76,63.95)--(124.65,67.77);
\pwdisks{1.2}{136.21/61.96,129.25/52.67,134.21/56.77,124.73/54.16,121.33/60.39,115.56/59.9,114.16/63.91,119.7/63.91,117.67/67.79,124.64/67.79,126.24/63.79,128.72/57.69,131.69/62.65,139.65/59.12,141.46/64.59,138.15/67.56,132.75/67.76}
\draw (118.68,34.13)--(125.61,32.7);
\draw (118.81,34.09)--(125.48,35.88);
\pwdisks{1.2}{125.39/35.85,125.47/32.68}
\path[draw=black,fill=black] (49.99,43.8)--(51.76,51.52);
\pwdisks{1.2}{51.79/51.49}
\path[draw=black] (61.47,32.8)--(61.39,25.59);
\path[draw=black] (61.66,32.62)--(64.11,27.6);
\pwdisks{1.2}{61.41/25.75,63.85/27.76}
\pwdisks{1.2}{61.56/32.8}
\path[draw=black] (29.37,35.24)--(21.83,32.52);
\pwdisks{1.2}{21.94/32.55}
\pwpoles{49.81/43.89,129.81/43.89}
\path[draw=black] (140.86,26.26)--(136.82,19.7);
\pwdisks{1.2}{140.75/26.27,143.67/25.89,146.27/26.2,148.95/26.81}
\path[draw=black] (140.87,26.32)--(140.96,18.38);
\pwdisks{1.2}{140.81/18.58,136.95/19.65,58.69/56.93}
\pwdisks{1.2}{57.77/51.16}
\pwdisks{1.2}{101.75/28.75}
\node[pwmark] at (29.78,35.16) {};\node[pwmark] at (143.93,32.95) {};
\path[draw=black,fill=black] (124.78,67.86)--(126.54,72.45);
\path[draw=black] (124.75,67.79)--(128.96,67.18);
\path[draw=black] (124.88,67.8)--(128.63,70.09);
\pwdisks{1.2}{126.56/72.49,128.63/69.98,129.1/67.11}
\pwdisks[ipedarkorange]{1.2}{155.34/52.72,24.6/55.68,16.15/42.57}}
\pwdeffig{catobs}{%
\useasboundingbox (0,0) rectangle (38.9,7.4);
\draw[ipefat] (3.2,3.7)--(19.2,3.7);
\fill[black] (0.7,1.2) rectangle (5.7,6.2);\fill[black] (0.2,0.7) rectangle (6.2,6.7) (1.2,1.7) rectangle (5.2,5.7);
\pwdisks{3}{19.2/3.7,35.2/3.7}
\draw[ipefat] (19.2,3.7)--(35.2,3.7);}
\pwdeffig{catobs2}{%
\useasboundingbox (0,0) rectangle (38.9,39.4);
\pwdisks{3}{35.2/35.7,35.2/3.7}
\draw[ipefat] (35.2,35.7)--(3.2,19.7);
\draw[ipefat] (3.2,19.7)--(35.2,3.7);
\pwdisks{3}{19.2/27.7,19.2/11.7}
\fill[black] (0.7,17.2) rectangle (5.7,22.2);\fill[black] (0.2,16.7) rectangle (6.2,22.7) (1.2,17.7) rectangle (5.2,21.7);}
\pwdeffig{colisionmarg1}{%
\useasboundingbox (0,0) rectangle (35.4,23.4);
\draw[ipefat,draw=pwLateral] (23.7,19.7)--(31.7,11.7);
\draw[ipefat,draw=pwLateral] (11.7,19.7)--(3.7,11.7);
\draw[ipefat] (11.7,19.7)--(23.7,19.7);
\draw[ipefat] (3.7,11.7)--(23.7,3.7);
\draw[ipefat] (3.7,11.7)--(11.7,3.7)--(23.7,3.7)--(31.7,11.7);
\fill[white] (3.7,11.7) circle[radius=2.5];\fill (3.7,11.7) circle[radius=3] (3.7,11.7) circle[radius=2];
\fill[white] (31.7,11.7) circle[radius=2.5];\fill (31.7,11.7) circle[radius=3] (31.7,11.7) circle[radius=2];
\pwdisks[pwLateral]{3}{11.7/19.7,23.7/19.7}
\pwdisks{3}{23.7/3.7,11.7/3.7}}
\pwdeffig{colisionmarg2}{%
\useasboundingbox (0,0) rectangle (35.4,23.4);
\draw[ipefat,draw=pwLateral] (23.7,19.7)--(31.7,11.7);
\draw[ipefat,draw=pwLateral] (11.7,19.7)--(3.7,11.7);
\draw[ipefat,draw=pwLateral] (11.7,19.7)--(23.7,19.7);
\draw[ipefat] (3.7,11.7)--(23.7,3.7);
\draw[ipefat] (3.7,11.7)--(11.7,3.7)--(23.7,3.7)--(31.7,11.7);
\fill[white] (3.7,11.7) circle[radius=2.5];\fill (3.7,11.7) circle[radius=3] (3.7,11.7) circle[radius=2];
\fill[white] (31.7,11.7) circle[radius=2.5];\fill (31.7,11.7) circle[radius=3] (31.7,11.7) circle[radius=2];
\pwdisks{3}{23.7/19.7,23.7/3.7,11.7/3.7}
\draw[ipefat] (11.7,19.7)--(23.7,3.7);
\pwdisks[pwLateral]{3}{11.7/19.7}}
\pwdeffig{colisionmarg3}{%
\useasboundingbox (0,0) rectangle (47.4,23.4);
\draw[ipefat,draw=pwLateral] (11.7,19.7)--(35.7,19.7);
\draw[ipefat] (3.7,11.7)--(11.7,3.7)--(35.7,3.7)--(43.7,11.7);
\draw[ipefat,draw=pwLateral] (11.7,19.7)--(3.7,11.7);
\fill[white] (3.7,11.7) circle[radius=2.5];\fill (3.7,11.7) circle[radius=3] (3.7,11.7) circle[radius=2];
\pwdisks{3}{11.7/3.7}
\draw[ipefat,draw=pwLateral] (35.7,19.7)--(43.7,11.7);
\fill[white] (43.7,11.7) circle[radius=2.5];\fill (43.7,11.7) circle[radius=3] (43.7,11.7) circle[radius=2];
\pwdisks{3}{35.7/19.7,35.7/3.7,11.7/19.7}
\draw[ipefat] (11.7,3.7)--(23.7,19.7);
\draw[ipefat] (23.7,19.7)--(35.7,3.7);
\pwdisks[pwLateral]{3}{23.7/19.7}}
\pwdeffig{dcater}{%
\useasboundingbox (0,0) rectangle (32.4,42.15);
\path[fill=pwDCat] (16.2,4.09)--(0.2,36.09)--(32.2,36.09)--cycle;
\draw[ipefat,fill] (16.12,4.92) circle[radius=3.87];
\pwdisks{1.8}{16.07/4.85}}
\pwdeffig{doora}{%
\useasboundingbox (0,0) rectangle (63.46,41.71);
\path[fill=pwDoor] (58.59,37.1)..controls(42.59,37.1)and(10.59,45.1)..(2.59,38.1)..controls(-5.41,31.1)and(10.59,9.1)..(42.59,5.1);
\path[draw,ipefat,fill=white] (42.59,5.1) circle[radius=4];
\draw[ipeheavier,fill] (58.56,36.81) circle[radius=4];
\draw[ipeheavier,fill] (58.56,36.81) circle[radius=1.83];}
\pwdeffig{downtriange}{%
\useasboundingbox (0,0) rectangle (18,18);
\draw[ipeultrafat] (9,17)--(1,1)--(17,1)--cycle;}
\pwdeffig{ex1bolb3}{%
\useasboundingbox (0,0) rectangle (149.62,145.23);
\path[fill=pwAttach,fill opacity=0.5] (37.03,133.14)..controls(36.59,138.23)and(37.96,141.81)..(33.15,143.42)..controls(28.33,145.03)and(17.33,144.67)..(10.76,139.78)..controls(4.19,134.88)and(2.06,125.46)..(4.79,119.98)..controls(7.53,114.51)and(15.12,112.99)..(22.18,112.85)..controls(29.24,112.72)and(35.77,113.97)..(38.98,114.53)..controls(42.2,115.08)and(42.09,114.95)..(40.91,118.19)..controls(39.73,121.44)and(37.47,128.05)..(37.03,133.14)--cycle;
\path[fill=pwStemPole,fill opacity=0.3] (90.52,33.61)..controls(92.56,32.45)and(90.5,25.8)..(90.14,21.39)..controls(89.78,16.99)and(91.13,14.82)..(92.56,12.86)..controls(93.99,10.91)and(95.52,9.17)..(96.24,7.88)..controls(96.95,6.6)and(96.86,5.78)..(96.37,5.28)..controls(95.87,4.78)and(94.96,4.6)..(92.81,4.41)..controls(90.66,4.23)and(87.28,4.04)..(84.96,3.35)..controls(82.65,2.66)and(81.41,1.47)..(79.47,1.18)..controls(77.54,0.89)and(74.91,1.5)..(72.83,1.44)..controls(70.76,1.39)and(69.25,0.68)..(67.79,0.7)..controls(66.33,0.72)and(64.92,1.48)..(62.99,1.54)..controls(61.06,1.59)and(58.61,0.94)..(57.37,1.8)..controls(56.13,2.66)and(56.09,5.02)..(56.07,7.38)..controls(56.06,9.73)and(56.07,12.08)..(56.1,14.05)..controls(56.13,16.02)and(56.19,17.61)..(56.24,18.84)..controls(56.3,20.06)and(56.36,20.92)..(56.97,21.58)..controls(57.59,22.23)and(58.75,22.69)..(60.78,23.03)..controls(62.81,23.37)and(65.7,23.6)..(68.33,23.82)..controls(70.96,24.05)and(73.32,24.27)..(75.35,24.69)..controls(77.38,25.11)and(79.06,25.73)..(81.91,28.1)..controls(84.75,30.46)and(88.75,34.59)..(90.52,33.61);
\path[fill=pwStemPole,fill opacity=0.3] (76.75,30.08)..controls(76.79,33.9)and(72.2,35.12)..(67.44,36.39)..controls(62.67,37.66)and(57.73,38.99)..(55.44,40.83)..controls(53.14,42.68)and(53.48,45.04)..(52.36,47.19)..controls(51.25,49.34)and(48.68,51.27)..(44.8,52.14)..controls(40.93,53)and(35.75,52.81)..(30.86,52.36)..controls(25.96,51.92)and(21.35,51.22)..(16.83,50.7)..controls(12.31,50.18)and(7.88,49.84)..(5.71,47.8)..controls(3.54,45.77)and(3.63,42.03)..(4.9,38.63)..controls(6.17,35.23)and(8.62,32.17)..(8.53,29.02)..controls(8.45,25.88)and(5.82,22.66)..(4.29,20.52)..controls(2.77,18.38)and(2.34,17.33)..(3.18,15.89)..controls(4.02,14.45)and(6.12,12.64)..(9.04,12.12)..controls(11.96,11.59)and(15.71,12.37)..(18.69,13.27)..controls(21.66,14.17)and(23.88,15.19)..(26.83,14.8)..controls(29.78,14.41)and(33.47,12.6)..(36.59,11.59)..controls(39.7,10.57)and(42.25,10.34)..(44.7,12.14)..controls(47.15,13.94)and(49.5,17.75)..(51.81,20.41)..controls(54.13,23.07)and(56.42,24.57)..(61.92,25.63)..controls(67.42,26.69)and(76.13,27.31)..(76.73,30.08);
\path[fill=pwAttach,fill opacity=0.5] (106.68,40.72)..controls(112.97,44.14)and(119.49,47.96)..(125.79,49.55)..controls(132.1,51.13)and(138.19,50.48)..(141.1,45.41)..controls(144.01,40.34)and(143.72,30.85)..(142.9,24.16)..controls(142.08,17.48)and(140.73,13.59)..(132.3,10.85)..controls(123.88,8.1)and(108.38,6.49)..(99.92,10.15)..controls(91.46,13.81)and(90.02,22.74)..(89.26,27.14)..controls(88.49,31.54)and(88.39,31.41)..(91.36,32.85)..controls(94.34,34.29)and(100.4,37.31)..(106.68,40.72)--cycle;
\path[fill=pwStemPole,fill opacity=0.3] (4.53,91.6)..controls(12.23,92.13)and(19.97,89.09)..(26.21,86.06)..controls(32.46,83.03)and(37.21,80.02)..(41.03,78.46)..controls(44.86,76.9)and(47.75,76.8)..(50.06,76.6)..controls(52.36,76.41)and(54.07,76.13)..(55.12,76.08)..controls(56.17,76.02)and(56.55,76.19)..(57.55,76.45)..controls(58.54,76.7)and(60.15,77.05)..(61.55,77.16)..controls(62.95,77.27)and(64.16,77.14)..(65.15,77.07)..controls(66.14,76.99)and(66.92,76.97)..(67.72,76.79)..controls(68.51,76.61)and(69.31,76.27)..(70.36,76.17)..controls(71.41,76.07)and(72.69,76.21)..(74.36,76.08)..controls(76.03,75.96)and(78.08,75.58)..(79.95,75.6)..controls(81.82,75.62)and(83.5,76.04)..(86.64,76.39)..controls(89.78,76.75)and(94.38,77.03)..(96.7,78.75)..controls(99.02,80.47)and(99.06,83.61)..(99.91,86.33)..controls(100.76,89.05)and(102.41,91.34)..(105.65,91.31)..controls(108.88,91.29)and(113.69,88.95)..(119.29,88.72)..controls(124.9,88.5)and(131.29,90.38)..(135.63,90.77)..controls(139.96,91.16)and(142.24,90.05)..(143.07,84.56)..controls(143.9,79.07)and(143.29,69.19)..(142.79,63.78)..controls(142.29,58.37)and(141.91,57.42)..(139.99,56.66)..controls(138.07,55.91)and(134.61,55.35)..(130.8,55.41)..controls(126.98,55.47)and(122.81,56.15)..(119.66,56.15)..controls(116.52,56.16)and(114.41,55.5)..(111.42,55.16)..controls(108.44,54.83)and(104.58,54.82)..(101.23,57.03)..controls(97.87,59.23)and(95.02,63.65)..(91.85,65.88)..controls(88.68,68.1)and(85.19,68.14)..(82.41,68.48)..controls(79.62,68.83)and(77.53,69.47)..(76.15,69.73)..controls(74.76,70)and(74.08,69.87)..(73.15,69.9)..controls(72.21,69.92)and(71.03,70.09)..(69.24,69.99)..controls(67.46,69.89)and(65.08,69.51)..(59.91,69.43)..controls(54.74,69.35)and(46.78,69.56)..(40.27,67.93)..controls(33.77,66.3)and(28.73,62.82)..(23.1,60.03)..controls(17.48,57.23)and(11.28,55.13)..(7.81,56.12)..controls(4.34,57.12)and(3.61,61.22)..(4.46,64.51)..controls(5.31,67.79)and(7.74,70.26)..(8,72.93)..controls(8.26,75.6)and(6.34,78.49)..(4.36,81.23)..controls(2.38,83.97)and(0.34,86.57)..(0.7,88.46)..controls(1.06,90.36)and(3.82,91.54)..(4.8,91.6);
\path[fill=pwStemPole,fill opacity=0.3] (70.55,114.29)..controls(63.54,121.46)and(56.3,125.53)..(50.27,129.71)..controls(44.24,133.89)and(39.42,138.18)..(42.89,140.72)..controls(46.35,143.26)and(58.09,144.05)..(69.14,144.53)..controls(80.19,145)and(90.54,145.15)..(96.75,140.95)..controls(102.96,136.75)and(105.02,128.2)..(110.94,127.61)..controls(116.85,127.02)and(126.6,134.39)..(133.51,136.52)..controls(140.41,138.64)and(144.47,135.52)..(146.66,131.46)..controls(148.84,127.39)and(149.14,122.39)..(148.92,117.45)..controls(148.71,112.51)and(147.97,107.63)..(146.33,103.98)..controls(144.69,100.33)and(142.14,97.91)..(139.21,96.59)..controls(136.29,95.26)and(132.99,95.02)..(129.91,94)..controls(126.82,92.98)and(123.96,91.17)..(121.4,91.06)..controls(118.85,90.94)and(116.61,92.53)..(114.8,95.5)..controls(113,98.48)and(111.62,102.86)..(109.64,106.06)..controls(107.66,109.26)and(105.09,111.29)..(101.12,112.11)..controls(97.15,112.93)and(91.78,112.54)..(86.61,111.96)..controls(81.43,111.38)and(76.44,110.62)..(70.53,114.32);
\path[fill=ipegreen,fill opacity=0.5] (74.05,115.59)..controls(75.03,116.14)and(76.96,117.49)..(77.07,119.6)..controls(77.18,121.7)and(75.47,124.56)..(74.47,126.14)..controls(73.48,127.73)and(73.19,128.05)..(72.98,128.18)..controls(72.77,128.31)and(72.63,128.26)..(71.97,127.14)..controls(71.31,126.02)and(70.12,123.84)..(70.2,121.74)..controls(70.28,119.63)and(71.64,117.6)..(72.34,116.46)..controls(73.04,115.31)and(73.07,115.05)..(74.05,115.59)--cycle;
\path[fill=pwBulbBlock,fill opacity=0.3] (74.17,60.96)..controls(74.87,62.34)and(76.22,65.01)..(76.22,67.26)..controls(76.21,69.51)and(74.84,71.34)..(74.04,72.33)..controls(73.24,73.31)and(73.01,73.45)..(72.5,72.29)..controls(72,71.12)and(71.22,68.66)..(71.36,66.28)..controls(71.49,63.9)and(72.53,61.6)..(73.01,60.48)..controls(73.49,59.35)and(73.4,59.39)..(73.4,59.45)..controls(73.39,59.51)and(73.46,59.59)..(74.17,60.96)--cycle;
\path[fill=ipegreen,fill opacity=0.5] (58.43,30.53)..controls(59.5,29.91)and(61.78,28.62)..(64.56,28.63)..controls(67.34,28.63)and(70.63,29.93)..(72.28,30.57)..controls(73.92,31.22)and(73.92,31.22)..(73.14,31.84)..controls(72.35,32.46)and(70.78,33.7)..(68.67,34.34)..controls(66.57,34.97)and(63.94,35)..(62.01,34.35)..controls(60.08,33.7)and(58.85,32.38)..(58.17,31.74)..controls(57.49,31.1)and(57.36,31.15)..(58.43,30.53)--cycle;
\path[fill=pwBulbBlock,fill opacity=0.3] (57.98,114.56)..controls(59.05,113.94)and(61.33,112.66)..(64.11,112.66)..controls(66.89,112.67)and(70.18,113.96)..(71.83,114.61)..controls(73.47,115.25)and(73.47,115.25)..(72.68,115.87)..controls(71.9,116.5)and(70.32,117.74)..(68.22,118.37)..controls(66.12,119.01)and(63.49,119.03)..(61.56,118.38)..controls(59.63,117.74)and(58.4,116.41)..(57.72,115.77)..controls(57.04,115.14)and(56.91,115.18)..(57.98,114.56)--cycle;
\path[fill=ipegreen,fill opacity=0.5] (75.18,114.23)..controls(76.25,113.61)and(78.53,112.33)..(81.11,112.4)..controls(83.69,112.47)and(86.57,113.91)..(87.98,114.63)..controls(89.39,115.36)and(89.33,115.37)..(88.74,115.93)..controls(88.16,116.48)and(87.05,117.56)..(85.18,118.12)..controls(83.32,118.68)and(80.69,118.7)..(78.75,118.05)..controls(76.82,117.4)and(75.59,116.08)..(74.92,115.44)..controls(74.24,114.8)and(74.11,114.85)..(75.18,114.23)--cycle;
\path[fill=pwBulbBlock,fill opacity=0.3] (75.05,113.67)..controls(73.3,115.17)and(73.34,115.07)..(71.82,114.22)..controls(70.3,113.37)and(67.21,111.78)..(65.26,108.36)..controls(63.31,104.93)and(62.5,99.67)..(62.17,95.35)..controls(61.84,91.03)and(62,87.65)..(63.97,84.04)..controls(65.94,80.43)and(69.71,76.59)..(71.63,74.66)..controls(73.55,72.73)and(73.6,72.71)..(76.03,75.13)..controls(78.45,77.56)and(83.24,82.43)..(84.96,87.98)..controls(86.67,93.52)and(85.3,99.73)..(82.84,104.4)..controls(80.37,109.06)and(76.81,112.17)..(75.05,113.67)--cycle;
\path[fill=pwBulbBlock,fill opacity=0.3] (74.27,47.12)..controls(74.98,48.49)and(76.33,51.17)..(76.32,53.42)..controls(76.32,55.67)and(74.95,57.5)..(74.23,58.43)..controls(73.5,59.36)and(73.42,59.39)..(71.84,59.17)..controls(70.26,58.96)and(67.17,58.5)..(64.83,56.62)..controls(62.5,54.75)and(60.92,51.46)..(62.52,49.36)..controls(64.12,47.27)and(68.9,46.36)..(71.25,45.93)..controls(73.6,45.5)and(73.51,45.55)..(73.5,45.61)..controls(73.5,45.67)and(73.56,45.75)..(74.27,47.12)--cycle;
\path[fill=pwBulbBlock,fill opacity=0.3] (74.42,30.55)..controls(75.49,29.93)and(77.77,28.65)..(80.55,28.66)..controls(83.33,28.66)and(86.62,29.95)..(88.27,30.6)..controls(89.91,31.25)and(89.91,31.25)..(89.13,31.87)..controls(88.34,32.49)and(86.76,33.73)..(84.66,34.37)..controls(82.56,35)and(79.93,35.03)..(78,34.38)..controls(76.07,33.73)and(74.84,32.41)..(74.16,31.77)..controls(73.48,31.13)and(73.35,31.17)..(74.42,30.55)--cycle;
\path[fill=pwBulbBlock,fill opacity=0.3] (42.08,114.33)..controls(43.16,113.71)and(45.43,112.43)..(48.21,112.44)..controls(50.99,112.44)and(54.28,113.73)..(55.93,114.38)..controls(57.57,115.03)and(57.57,115.03)..(56.79,115.65)..controls(56,116.27)and(54.43,117.51)..(52.32,118.15)..controls(50.22,118.78)and(47.59,118.81)..(45.66,118.16)..controls(43.73,117.51)and(42.5,116.19)..(41.82,115.55)..controls(41.14,114.91)and(41.01,114.95)..(42.08,114.33)--cycle;
\path[fill=pwBulbBlock,fill opacity=0.3] (74.24,32.45)..controls(74.95,33.82)and(76.3,36.5)..(76.29,38.75)..controls(76.28,41)and(74.92,42.83)..(74.11,43.81)..controls(73.31,44.8)and(73.08,44.93)..(72.58,43.77)..controls(72.07,42.61)and(71.3,40.14)..(71.43,37.76)..controls(71.57,35.38)and(72.61,33.09)..(73.08,31.96)..controls(73.56,30.83)and(73.48,30.88)..(73.47,30.94)..controls(73.46,31)and(73.53,31.07)..(74.24,32.45)--cycle;
\path[fill=ipegreen,fill opacity=0.5] (57.46,72.45)..controls(58.53,71.83)and(60.81,70.55)..(63.59,70.56)..controls(66.37,70.56)and(69.66,71.85)..(71.31,72.5)..controls(72.95,73.15)and(72.95,73.15)..(71.61,73.5)..controls(70.26,73.86)and(67.57,74.57)..(65.47,75.2)..controls(63.37,75.84)and(61.85,76.4)..(60.48,76.01)..controls(59.11,75.63)and(57.88,74.31)..(57.2,73.67)..controls(56.52,73.03)and(56.39,73.07)..(57.46,72.45)--cycle;
\path[fill=ipegreen,fill opacity=0.5] (89.4,73.58)..controls(88.95,73.99)and(87.93,74.86)..(86.86,75.21)..controls(85.79,75.56)and(84.68,75.39)..(82.41,74.96)..controls(80.14,74.53)and(76.72,73.83)..(75,73.48)..controls(73.29,73.14)and(73.29,73.14)..(74.63,72.78)..controls(75.97,72.42)and(78.66,71.7)..(80.76,71.06)..controls(82.86,70.42)and(84.38,69.86)..(85.75,70.24)..controls(87.12,70.62)and(88.36,71.93)..(89.04,72.57)..controls(89.72,73.21)and(89.85,73.16)..(89.4,73.58)--cycle;
\path[fill=ipegreen,fill opacity=0.5] (76.95,20.11)..controls(77.82,20.24)and(79.65,20.63)..(81.13,21.34)..controls(82.62,22.05)and(83.75,23.08)..(85.04,24.78)..controls(86.32,26.48)and(87.76,28.86)..(88.46,30.11)..controls(89.16,31.37)and(89.11,31.49)..(88.12,30.82)..controls(87.13,30.15)and(85.2,28.69)..(83.36,27.61)..controls(81.52,26.53)and(79.78,25.83)..(78.61,24.67)..controls(77.44,23.51)and(76.84,21.9)..(76.5,21.02)..controls(76.16,20.13)and(76.07,19.99)..(76.95,20.11)--cycle;
\path[fill=ipeblue,fill opacity=0.1] (70.7,113.97)..controls(68.19,112.65)and(63.12,109.9)..(59.95,107.46)..controls(56.78,105.03)and(55.5,102.91)..(51.15,101.26)..controls(46.81,99.62)and(39.4,98.45)..(36.51,95.16)..controls(33.61,91.87)and(35.23,86.46)..(39.13,83.13)..controls(43.03,79.79)and(49.2,78.54)..(54.05,78.09)..controls(58.89,77.64)and(62.41,78)..(65.39,77.29)..controls(68.38,76.57)and(70.83,74.79)..(72.05,73.89)..controls(73.28,73)and(73.28,73)..(75.75,73.8)..controls(78.23,74.6)and(83.18,76.21)..(87.31,78.93)..controls(91.44,81.66)and(94.73,85.5)..(97.61,88.88)..controls(100.49,92.27)and(102.94,95.19)..(104.14,98.04)..controls(105.35,100.9)and(105.29,103.7)..(104.65,105.44)..controls(104.01,107.19)and(102.77,107.9)..(97.42,109.33)..controls(92.07,110.76)and(82.61,112.92)..(77.9,114.05)..controls(73.18,115.18)and(73.22,115.29)..(70.7,113.97)--cycle;
\path[fill=ipeblue,fill opacity=0.1] (70.95,60.21)..controls(68.34,61.22)and(63.18,63.24)..(58.35,64.6)..controls(53.53,65.96)and(49.04,66.67)..(46.96,64.74)..controls(44.88,62.81)and(45.19,58.23)..(47.69,54.93)..controls(50.18,51.63)and(54.86,49.59)..(59.51,48.19)..controls(64.16,46.78)and(68.78,46.01)..(71.15,45.6)..controls(73.51,45.19)and(73.61,45.13)..(75.94,46.2)..controls(78.27,47.27)and(82.83,49.47)..(82.83,51.82)..controls(82.82,54.18)and(78.25,56.68)..(75.93,57.94)..controls(73.62,59.19)and(73.56,59.2)..(70.95,60.21)--cycle;
\path[fill=pwStemPole,fill opacity=0.3] (69.62,59.93)..controls(69.49,58.27)and(70.59,56.56)..(71.94,55.6)..controls(73.29,54.65)and(74.89,54.44)..(76.45,55.22)..controls(78,56)and(79.51,57.77)..(79.5,59.25)..controls(79.5,60.72)and(77.98,61.9)..(76.56,62.78)..controls(75.13,63.66)and(73.8,64.24)..(72.46,63.72)..controls(71.11,63.21)and(69.75,61.59)..(69.62,59.93)--cycle;
\path[fill=pwStemPole,fill opacity=0.3] (68.88,45.74)..controls(68.82,44.44)and(70.19,42.8)..(71.53,41.84)..controls(72.88,40.88)and(74.22,40.6)..(75.94,41.33)..controls(77.66,42.05)and(79.77,43.77)..(79.76,45.25)..controls(79.76,46.72)and(77.64,47.95)..(75.98,48.52)..controls(74.33,49.1)and(73.13,49.03)..(71.78,48.51)..controls(70.44,48)and(68.95,47.04)..(68.88,45.74)--cycle;
\path[fill=pwStemPole,fill opacity=0.3] (53.24,115.39)..controls(53.15,114)and(54.25,112.29)..(55.76,111.35)..controls(57.27,110.4)and(59.18,110.21)..(60.35,110.96)..controls(61.52,111.7)and(61.93,113.38)..(61.77,115.21)..controls(61.61,117.04)and(60.88,119.02)..(59.81,119.67)..controls(58.74,120.31)and(57.33,119.6)..(55.98,118.72)..controls(54.62,117.84)and(53.34,116.78)..(53.24,115.39)--cycle;
\path[fill=pwStemPole,fill opacity=0.3] (5.02,110.58)..controls(1.55,108.97)and(0.85,104.74)..(1.45,101.24)..controls(2.05,97.73)and(3.96,94.94)..(8.88,93.7)..controls(13.8,92.46)and(21.72,92.78)..(28.61,96.35)..controls(35.49,99.92)and(41.34,106.76)..(43.3,111.31)..controls(45.27,115.87)and(43.34,118.15)..(41.22,118)..controls(39.1,117.85)and(36.79,115.28)..(33.37,113.57)..controls(29.96,111.87)and(25.45,111.03)..(20.08,111.11)..controls(14.71,111.19)and(8.49,112.19)..(5.02,110.58)--cycle;
\draw (9.46,129.19)--(9.52,122.28)--(24.74,115.34)--(41.35,115.02);
\draw (25.33,122.16)--(24.74,115.34);
\draw (76.16,20.29)--(60.16,4.29);
\path[draw] (88.98,31.31)--(84.22,16.29)--cycle;
\path[draw=ipeblue] (89.17,101.19)--(97.19,94.23);
\path[draw=ipeblue] (89.17,101.19)--(89.2,94.2);
\path[draw=ipeblue] (81.18,101.16)--(97.16,101.22);
\path[draw=ipeblue] (81.18,101.16)--(89.14,108.18);
\path[draw=ipeblue] (65.19,101.09)--(81.18,101.16);
\pwdisks[ipeblue]{1.8}{89.2/101.12}
\draw (73.3,73.16)--(81.23,87.18)--(81.18,101.16)--(73.13,115.11);
\draw (73.3,73.16)--(65.25,87.11)--(65.19,101.09)--(73.13,115.11);
\draw (73.46,31.21)--(73.29,73.15);
\draw (41.35,31.25)--(9.42,45.27);
\draw (41.35,31.25)--(25.52,24.07);
\draw (41.47,73.2)--(9.46,59.26);
\draw (41.47,73.2)--(9.54,87.22);
\draw (105.41,73.12)--(137.42,87.06);
\draw (105.41,73.12)--(137.34,59.1);
\draw (105.29,31.17)--(137.3,45.11);
\draw (105.29,31.17)--(137.22,17.15);
\pwdisks{1.8}{137.42/87.06,121.41/80.09,105.41/73.12,137.34/59.1,121.37/66.11,105.29/31.17,121.25/24.16,137.22/17.15,137.3/45.11,121.29/38.14,41.47/73.2,25.5/80.21,9.54/87.22,9.46/59.26,25.46/66.23,9.42/45.27,25.38/38.26,41.35/31.25,25.34/24.28}
\draw (57.47,31.14)--(41.49,31.08);
\draw (57.31,73.09)--(41.32,73.03);
\draw (105.43,31.33)--(89.44,31.27);
\draw (105.26,73.28)--(89.28,73.22);
\path[draw=ipeblue] (89.11,115.16)--(73.13,115.09);
\path[draw=ipeblue] (73.12,115.1)--(57.14,115.03);
\draw (41.3,115.15)--(9.29,101.21);
\draw (41.3,115.15)--(9.37,129.17);
\pwdisks{1.8}{121.24/122.04,105.24/115.07,121.2/108.06,25.33/122.16,25.29/108.18}
\path[draw=ipeblue] (57.14,115.03)--(41.15,114.97);
\draw (105.09,115.22)--(89.11,115.16);
\pwdisks[ipeblue]{1.8}{65.43/101.43,81.41/101.49}
\path[draw=ipeblue] (49.26,87.05)--(41.27,87.02);
\path[draw=ipeblue] (49.26,87.05)--(41.24,94.01);
\pwdisks{1.8}{9.38/129.11}
\pwdisks[ipeblue]{1.8}{97.11/94.34,97.17/101.21,89.16/108.21,41.26/93.95,41.33/87.03}
\pwdisks{1.8}{49.41/47.11}
\draw (41.36,31.12)--(49.3,47.15)--(41.36,31.12)--cycle;
\draw (41.36,31.12)--(33.3,47.09)--(41.36,31.12)--cycle;
\pwdisks{1.8}{33.41/47.04}
\draw (89.36,31.31)--(97.43,15.35)--(105.36,31.38);
\pwdisks{1.8}{97.37/15.23}
\draw (105.09,114.97)--(121.25,108.14);
\draw (105.34,115.04)--(121.21,122.04);
\draw (73.61,45.21)--(64.94,52.1)--(72.97,59.07);
\draw (121.52,107.84)--(137.29,99.53);
\draw (121.18,108.15)--(136.61,116.3);
\draw (121.34,107.88)--(121.41,95.54);
\pwdisks{1.8}{121.44/95.71,137.12/99.66,136.72/116.34}
\pwdisks{1.8}{24.98/115.23}
\draw (105.27,73.52)--(105.41,59.66);
\draw (105.16,87.52)--(105.3,73.66);
\draw (121.36,66.29)--(137.06,72.54);
\pwdisks{1.8}{137.2/72.6,105.17/87.47,105.39/59.68}
\path[draw=ipeblue] (73.46,31.21)--(57.47,31.14);
\path[draw=ipeblue] (89.44,31.27)--(73.46,31.2);
\pwpoles{73.55/31.22}
\path[draw=ipeblue] (65.25,87.11)--(49.26,87.05);
\path[draw=ipeblue] (65.25,87.11)--(81.23,87.18);
\path[draw=ipeblue] (65.25,87.11)--(73.21,94.13)--(81.23,87.18);
\path[draw=ipeblue] (65.25,87.11)--(57.28,80.09);
\path[draw=ipeblue] (89.28,73.22)--(73.29,73.15);
\path[draw=ipeblue] (73.29,73.16)--(57.31,73.09);
\pwdisks[ipeturquoise]{1.8}{57.45/73.18}
\pwdisks[ipeblue]{1.8}{65.49/87.44,81.47/87.51}
\path[draw=ipeblue] (57.26,87.08)--(57.23,94.07);
\path[draw=ipeblue] (49.26,87.05)--(49.24,94.04);
\pwdisks[ipeblue]{1.8}{89.23/94.28,73.23/94.15,57.34/80.21,57.23/87.04,57.23/93.94,49.28/93.98,49.16/86.99}
\path[draw=ipeblue] (64.7,52.44)--(53.24,62.52);
\pwdisks[ipeblue]{1.8}{53.23/62.54,58.89/57.73}
\pwdisks[ipeturquoise]{1.8}{89.42/73.14,89.25/115.09,57.47/31.14}
\pwdisks{1.8}{97.16/31.29}
\draw (97.56,31.95)--(97.57,16.59);
\draw (121.04,122.13)--(134.36,128.1);
\pwdisks{1.8}{134.26/128.17}
\draw (25.23,24)--(9.35,17.04);
\pwdisks{1.8}{9.41/17.08}
\draw (25.22,23.89)--(38.97,16.89);
\pwdisks{1.8}{38.88/16.88}
\path[draw=ipedarkblue] (73.26,114.95)--(73.2,127.62);
\pwpoles{73.28/115.11}
\draw (52.23,136.14)--(92.23,136.14);
\pwdisks{1.8}{73.19/136.3,92.11/136.09,52.35/136.16,63.54/136.08,82.98/136.33}
\draw (73.15,127.55)--(73.09,135.86);
\draw (82.98,136.09)--(89.88,128.25);
\pwdisks{1.8}{89.83/128.34}
\pwdisks[ipeturquoise]{1.8}{73/127.73}
\draw (68.34,12.15)--(68.34,20.15);
\draw (68.34,12.15)--(76.34,12.15);
\draw[fill] (68.29,20.14)--(60.29,20.14);
\pwdisks{1.8}{60.34/20.15,68.34/20.15}
\path[draw] (84.15,16.33)--(92.2,8.3)--cycle;
\path[draw] (84.01,16.34)--(83.98,8.23)--cycle;
\pwdisks{1.8}{84.08/16.28,92.24/8.26,83.96/8.19}
\draw[fill] (88.93,31.19)--(76.62,20.18);
\pwpoles[fill=black!35]{89.3/31.19}
\pwdisks[ipeturquoise]{1.8}{76.34/20.15}
\pwdisks{1.8}{76.34/12.15,76.34/4.15,68.34/12.15,60.34/4.15}
\draw (76.16,12.29)--(76.16,4.29);
\pwdisks{1.8}{9.42/122.28}
\draw (9.47,129.44)--(16.24,136.37);
\pwdisks{1.8}{16.19/136.35,24.19/140.35,24.19/132.35}
\draw (16.16,136.29)--(24.16,140.29);
\draw (16.16,136.29)--(24.16,132.29);
\draw (24.16,140.29)--(32.16,140.29);
\pwdisks{1.8}{32.19/140.35,20.19/96.35}
\draw (25.31,108.21)--(20.16,96.29);
\pwdisks{1.8}{17.18/104.66,9.4/101.21,9.02/108.57}
\draw (9.1,108.46)--(17.72,104.71);
\pwdisks{1.8}{9.25/95.84}
\draw (9.36,95.89)--(19.96,96.35)--(19.96,96.27);
\draw (20.31,96.35)--(30.48,100.57);
\pwdisks{1.8}{30.25/100.57,13.7/77.03,13.65/68.98}
\draw (13.61,77.22)--(25.24,79.99);
\draw (13.8,69.21)--(25.49,66.1);
\pwdisks{1.8}{24.14/48.8,13.81/31.22}
\draw (24.18,48.83)--(25.35,38.26);
\draw (25.35,38.26)--(14.04,31.17);
\pwdisks{1.8}{129.63/83.66,129.31/103.76,136.85/30.9}
\draw (121.35,38.13)--(137.09,30.83);
\pwpoles[fill=black!35]{41.3/115.15}
\pwpoles{57.28/115.13,73.44/73.16,73.4/59.18,73.36/45.19}
\pwdisks[ipeblue]{1.8}{65.03/52.05}
\path[draw=black,ipeheavier] (102.17,34.57)--(102.17,27.88)--(108.49,27.88)--(108.49,34.57)--cycle;
\path[draw=black,ipeheavier] (6.34,132.71)--(6.34,126.02)--(12.66,126.02)--(12.66,132.71)--cycle;}
\pwdeffig{forest_cat}{%
\useasboundingbox (0,0) rectangle (211.8,20.4);
\draw (145.9,2.5)--(209.9,2.5);
\fill[nonzero rule] (1.9,2.5) circle[radius=1.2] (129.9,2.5) circle[radius=1.8];
\draw (1.9,2.5)--(129.9,2.5);
\draw (9.9,18.5)--(17.9,2.5);
\draw (17.9,2.5)--(17.9,18.5);
\draw (17.9,2.5)--(25.9,18.5);
\draw (33.9,2.5)--(33.9,18.5);
\draw (49.9,2.5)--(45.9,18.5);
\draw (49.9,2.5)--(53.9,18.5);
\draw (69.9,18.5)--(81.9,2.5);
\draw (77.9,18.5)--(81.9,2.5);
\draw (85.9,18.5)--(81.9,2.5);
\draw (81.9,2.5)--(93.9,18.5);
\draw (97.9,2.5)--(101.9,18.5);
\draw (109.9,18.5)--(113.9,2.5);
\draw (113.9,2.5)--(117.9,18.5);
\pwdisks{1.2}{9.9/18.5,17.9/18.5,25.9/18.5,33.9/18.5,45.9/18.5,53.9/18.5,69.9/18.5,77.9/18.5,85.9/18.5,93.9/18.5,109.9/18.5,117.9/18.5,101.9/18.5}
\pwdisks[ipeblue]{1.8}{17.9/2.5,33.9/2.5,49.9/2.5,65.9/2.5,81.9/2.5,97.9/2.5,113.9/2.5}
\pwdisks{1.8}{145.9/2.5}
\draw (153.9,18.5)--(161.9,2.5);
\draw (161.9,2.5)--(161.9,18.5);
\draw (161.9,2.5)--(169.9,18.5);
\draw (177.9,2.5)--(177.9,18.5);
\draw (193.9,2.5)--(189.9,18.5);
\draw (193.9,2.5)--(197.9,18.5);
\pwdisks{1.2}{153.9/18.5,161.9/18.5,169.9/18.5,177.9/18.5,189.9/18.5,197.9/18.5}
\pwdisks[ipeblue]{1.8}{161.9/2.5,177.9/2.5,193.9/2.5}
\pwdisks{1.2}{209.9/2.5}}
\pwdeffig{g9ooneb_1}{%
\useasboundingbox (0,0) rectangle (228.13,48.09);
\path[draw=pwFlap,ipeheavier] (16.76,21.15)..controls(4.9,13.22)and(0.9,11.22)..(2.03,7.83)..controls(3.16,4.45)and(9.41,-0.33)..(16.8,21.25);
\path[draw,ipeheavier,fill=ipelightgray] (38.23,9.45)..controls(14.23,9.45)and(14.23,21.45)..(19.57,28.79)..controls(24.9,36.12)and(35.57,38.79)..(43.57,40.12)..controls(51.57,41.45)and(56.9,41.45)..(62.23,38.79)..controls(67.57,36.12)and(72.9,30.79)..(74.23,25.45)..controls(75.57,20.12)and(72.9,14.79)..(67.57,12.12)..controls(62.23,9.45)and(54.23,9.45)..(38.23,9.45);
\path[draw=pwFlap,ipeheavier] (28.27,35.92)..controls(35.46,50.06)and(26.36,48.3)..(23.89,45.53)..controls(21.42,42.76)and(25.58,38.98)..(28.27,35.92);
\path[draw=pwFlap,ipeheavier] (16.9,21.22)..controls(4.9,29.22)and(0.9,27.22)..(0.9,24.22)..controls(0.9,21.22)and(4.9,17.22)..(16.9,21.22);
\path[draw=pwFlap,ipeheavier] (74.72,23.59)..controls(90.08,25.1)and(88.42,33.9)..(84.82,35.32)..controls(81.21,36.73)and(75.66,30.77)..(74.72,23.59);
\path[draw=pwFlap,ipeheavier] (69.92,13.68)..controls(66.9,5.02)and(78.44,5.34)..(84.47,7.49)..controls(90.49,9.63)and(90.99,13.61)..(69.97,13.79);
\pwdisks{1.8}{28.53/35.89}
\fill[ipeseagreen] (28.53,35.89) circle[radius=1.5];\fill[ipeseagreen] (28.53,35.89) circle[radius=1.8] (28.53,35.89) circle[radius=1.2];
\pwdisks{1.8}{28.53/35.89,69.99/13.68}
\fill[ipeseagreen] (69.99,13.68) circle[radius=1.5];\fill[ipeseagreen] (69.99,13.68) circle[radius=1.8] (69.99,13.68) circle[radius=1.2];
\pwdisks{1.8}{69.99/13.68}
\node[ipel,font=\footnotesize] at (40.33,21.8) {$\overline{B}$};
\path[draw=ipeseagreen] (198.49,19.23)--(218.23,17.45)--(218.23,5.45)--(198.45,19.22);
\path[draw=ipeseagreen] (140.92,17.38)--(126.23,33.45)--(138.23,37.45)--(140.54,17.41);
\path[draw=pwFlap,ipeheavier] (140.76,17.15)..controls(128.9,9.22)and(124.9,7.22)..(126.03,3.83)..controls(127.16,0.45)and(133.41,-4.33)..(140.8,17.25);
\path[draw,ipeheavier,fill=ipelightgray] (162.23,5.45)..controls(138.23,5.45)and(138.23,17.45)..(143.57,24.79)..controls(148.9,32.12)and(159.57,34.79)..(167.57,36.12)..controls(175.57,37.45)and(180.9,37.45)..(186.23,34.79)..controls(191.57,32.12)and(196.9,26.79)..(198.23,21.45)..controls(199.57,16.12)and(196.9,10.79)..(191.57,8.12)..controls(186.23,5.45)and(178.23,5.45)..(162.23,5.45);
\path[draw=pwFlap,ipeheavier] (152.27,31.92)..controls(159.46,46.06)and(150.36,44.3)..(147.89,41.53)..controls(145.42,38.76)and(149.58,34.98)..(152.27,31.92);
\path[draw=pwFlap,ipeheavier] (140.9,17.22)..controls(128.9,25.22)and(124.9,23.22)..(124.9,20.22)..controls(124.9,17.22)and(128.9,13.22)..(140.9,17.22);
\path[draw=pwFlap,ipeheavier] (198.72,19.59)..controls(214.08,21.1)and(212.42,29.9)..(208.82,31.32)..controls(205.21,32.73)and(199.66,26.77)..(198.72,19.59);
\path[draw=pwFlap,ipeheavier] (193.92,9.68)..controls(190.9,1.02)and(202.44,1.34)..(208.47,3.49)..controls(214.49,5.63)and(214.99,9.61)..(193.97,9.79);
\pwdisks{1.8}{152.53/31.89}
\fill[ipeseagreen] (152.53,31.89) circle[radius=1.5];\fill[ipeseagreen] (152.53,31.89) circle[radius=1.8] (152.53,31.89) circle[radius=1.2];
\pwdisks{1.8}{152.53/31.89,193.99/9.68}
\fill[ipeseagreen] (193.99,9.68) circle[radius=1.5];\fill[ipeseagreen] (193.99,9.68) circle[radius=1.8] (193.99,9.68) circle[radius=1.2];
\pwdisks{1.8}{193.99/9.68}
\node[ipel,font=\footnotesize] at (164.33,17.8) {$\overline{B}$};
\pwdisks[ipeseagreen]{1.2}{126.23/33.45,138.23/37.45,126.23/45.45}
\path[draw=ipeseagreen] (126.23,45.45)--(126.23,33.45);
\path[draw=ipeseagreen] (126.23,45.45)--(138.23,37.45);
\path[draw=ipeseagreen] (218.23,17.45)--(226.23,9.45)--(218.23,5.45);
\pwdisks[ipeseagreen]{1.2}{218.23/17.45,226.23/9.45,218.23/5.45}
\node[pwmark] at (16.51,21.07) {};\node[pwmark] at (74.66,23.56) {};\node[pwmark] at (140.45,17.36) {};\node[pwmark] at (199.04,19.41) {};
\node[ipel,font=\footnotesize] at (144.77,16.92) {$a_1$};
\node[ipel,font=\footnotesize] at (20.09,19.25) {$a_1$};
\node[ipel,font=\footnotesize] at (61.88,22.53) {$a_2$};
\node[ipel,font=\footnotesize] at (186.6,18.53) {$a_2$};}
\pwdeffig{hair2}{%
\useasboundingbox (0,0) rectangle (28.82,49.61);
\path[fill=pwLock] (14.39,4.92)..controls(-9.59,44.9)and(2.43,48.91)..(14.43,48.91)..controls(26.43,48.91)and(38.41,44.9)..(14.39,4.92);
\draw[ipefat,fill] (14.39,4.92) circle[radius=3.87];
\pwdisks{1.8}{14.39/4.92}}
\pwdeffig{IA1}{%
\useasboundingbox (0,0) rectangle (152.4,64.4);
\path[fill=pwSeq] (36.99,51.05)..controls(39.04,51.85)and(40.64,52.04)..(41.85,51.88)..controls(43.06,51.73)and(43.9,51.22)..(45.07,50.47)..controls(46.25,49.72)and(47.76,48.73)..(49.31,47.84)..controls(50.85,46.96)and(52.43,46.19)..(54.02,45.4)..controls(55.62,44.6)and(57.23,43.78)..(58.42,42.92)..controls(59.62,42.06)and(60.39,41.17)..(60.02,40.07)..controls(59.65,38.96)and(58.15,37.65)..(56.2,37.44)..controls(54.25,37.22)and(51.86,38.1)..(49.78,39.24)..controls(47.7,40.39)and(45.92,41.8)..(44.15,42.75)..controls(42.38,43.69)and(40.61,44.17)..(38.93,44.23)..controls(37.26,44.29)and(35.67,43.94)..(34.05,43.25)..controls(32.43,42.56)and(30.77,41.55)..(29.26,40.43)..controls(27.74,39.32)and(26.38,38.11)..(25.11,37.67)..controls(23.85,37.23)and(22.67,37.56)..(21.9,38.59)..controls(21.13,39.62)and(20.76,41.34)..(22.16,42.93)..controls(23.57,44.53)and(26.75,45.98)..(29.59,47.42)..controls(32.44,48.85)and(34.94,50.25)..(36.99,51.05)--cycle;
\draw[ipeheavier] (16.12,32.48)..controls(36.12,52.48)and(44.12,52.48)..(64.12,32.48);
\draw[ipeheavier] (16.12,32.48)--(64.12,32.48);
\node[ipel] at (8.12,40.48) {$p_{1}$};
\node[ipel] at (64.12,40.48) {$p_{2}$};
\node[ipel] at (36.12,56.48) {${\sf S}_{1}$};
\node[pwpole] at (16.42,32.38) {};
\node[pwpole] at (64.07,32.56) {};
\path[fill=pwSeq] (113.64,25.41)..controls(116.59,25.39)and(120.54,25.99)..(123.95,26.97)..controls(127.36,27.94)and(130.21,29.3)..(132.3,29.7)..controls(134.39,30.11)and(135.71,29.57)..(136.91,28.03)..controls(138.11,26.49)and(139.18,23.94)..(134.76,21.37)..controls(130.34,18.8)and(120.43,16.21)..(112.73,16.75)..controls(105.02,17.29)and(99.53,20.96)..(97.95,23.62)..controls(96.37,26.28)and(98.7,27.92)..(100.82,28.27)..controls(102.95,28.62)and(104.88,27.68)..(106.81,26.88)..controls(108.75,26.09)and(110.69,25.44)..(113.64,25.41)--cycle;
\draw[ipeheavier] (92.2,32.2)..controls(108.2,16.2)and(124.2,16.2)..(140.2,32.2);
\path[fill=pwSeq] (112.99,51.05)..controls(115.04,51.85)and(116.64,52.04)..(117.85,51.88)..controls(119.06,51.73)and(119.9,51.22)..(121.07,50.47)..controls(122.25,49.72)and(123.76,48.73)..(125.31,47.84)..controls(126.85,46.96)and(128.43,46.19)..(130.02,45.4)..controls(131.62,44.6)and(133.23,43.78)..(134.42,42.92)..controls(135.62,42.06)and(136.39,41.17)..(136.02,40.07)..controls(135.65,38.96)and(134.15,37.65)..(132.2,37.44)..controls(130.25,37.22)and(127.86,38.1)..(125.78,39.24)..controls(123.7,40.39)and(121.92,41.8)..(120.15,42.75)..controls(118.38,43.69)and(116.61,44.17)..(114.93,44.23)..controls(113.26,44.29)and(111.67,43.94)..(110.05,43.25)..controls(108.43,42.56)and(106.77,41.55)..(105.26,40.43)..controls(103.74,39.32)and(102.38,38.11)..(101.11,37.67)..controls(99.85,37.23)and(98.67,37.56)..(97.9,38.59)..controls(97.13,39.62)and(96.76,41.34)..(98.16,42.93)..controls(99.57,44.53)and(102.75,45.98)..(105.59,47.42)..controls(108.44,48.85)and(110.94,50.25)..(112.99,51.05)--cycle;
\draw[ipeheavier] (92.12,32.48)..controls(112.12,52.48)and(120.12,52.48)..(140.12,32.48);
\node[ipel] at (84.12,40.48) {$p_{1}$};
\node[ipel] at (140.12,40.48) {$p_{2}$};
\node[ipel] at (112.12,56.48) {${\sf S}_{1}$};
\node[pwpole] at (92.42,32.38) {};
\node[pwpole] at (140.07,32.56) {};
\node[ipel] at (112.59,4.33) {${\sf S}_{1}$};
\pwdisks{1.8}{40.13/47.47,116.49/47.38,116.32/20.07}}
\pwdeffig{IA21ai}{%
\useasboundingbox (0,0) rectangle (100.4,68.4);
\path[fill=pwSeq] (26.2,15.53)..controls(24.2,16.2)and(24.2,16.2)..(22.87,14.87)..controls(21.53,13.53)and(18.87,10.87)..(20.2,8.87)..controls(21.53,6.87)and(26.87,5.53)..(30.87,4.87)..controls(34.87,4.2)and(37.53,4.2)..(40.87,4.2)..controls(44.2,4.2)and(48.2,4.2)..(52.87,4.2)..controls(57.53,4.2)and(62.87,4.2)..(67.53,5.53)..controls(72.2,6.87)and(76.2,9.53)..(77.53,11.53)..controls(78.87,13.53)and(77.53,14.87)..(74.87,14.87)..controls(72.2,14.87)and(68.2,13.53)..(64.2,12.87)..controls(60.2,12.2)and(56.2,12.2)..(51.53,12.2)..controls(46.87,12.2)and(41.53,12.2)..(36.87,12.87)..controls(32.2,13.53)and(28.2,14.87)..(26.2,15.53)--cycle;
\path[fill=pwLock] (43.68,43.75)..controls(37.68,55.18)and(41.6,56.02)..(43.81,55.98)..controls(46.02,55.93)and(46.52,54.99)..(46.63,53.87)..controls(46.75,52.74)and(46.48,51.43)..(43.94,44.15);
\path[fill=pwSeq] (77.03,39.84)..controls(78.32,38.98)and(79.93,37.18)..(80.63,36.09)..controls(81.32,34.99)and(81.1,34.6)..(80.4,33.81)..controls(79.7,33.02)and(78.53,31.83)..(76.92,32.17)..controls(75.31,32.52)and(73.26,34.41)..(72.67,36.06)..controls(72.08,37.71)and(72.95,39.12)..(73.86,39.87)..controls(74.78,40.62)and(75.74,40.7)..(77.03,39.84)--cycle;
\path[fill=pwSeq] (25.72,40.94)..controls(27.07,40.57)and(28.38,38.87)..(28.38,37.61)..controls(28.39,36.35)and(27.11,35.52)..(25.82,34.48)..controls(24.54,33.43)and(23.26,32.17)..(21.99,32.41)..controls(20.72,32.64)and(19.47,34.38)..(19.4,35.8)..controls(19.33,37.22)and(20.43,38.31)..(21.69,39.34)..controls(22.95,40.36)and(24.36,41.31)..(25.72,40.94)--cycle;
\path[fill=pwPencilFill] (75.52,29.11)..controls(72.97,32.19)and(70.86,35.46)..(70.46,37.76)..controls(70.05,40.05)and(71.34,41.37)..(69.17,43.06)..controls(67,44.75)and(61.35,46.79)..(60.86,44.06)..controls(60.37,41.32)and(65.04,33.79)..(69.81,28.99)..controls(74.58,24.18)and(79.45,22.1)..(81.85,21.1)..controls(84.25,20.11)and(84.17,20.2)..(82.63,21.68)..controls(81.09,23.17)and(78.08,26.04)..(75.52,29.11)--cycle;
\path[fill=pwSeq] (46.01,41.3)..controls(45.93,40.16)and(46.55,40.37)..(48.78,40.37)..controls(51.01,40.37)and(54.84,40.16)..(56.89,40)..controls(58.94,39.83)and(59.19,39.71)..(59.39,40.95)..controls(59.59,42.18)and(59.73,44.78)..(59.43,46.04)..controls(59.13,47.31)and(58.39,47.25)..(56.23,47.18)..controls(54.07,47.11)and(50.49,47.03)..(48.83,47.07)..controls(47.17,47.11)and(47.42,47.27)..(47.16,46.11)..controls(46.89,44.94)and(46.1,42.44)..(46.01,41.3)--cycle;
\path[fill=pwPencilFill] (23.53,24.87)..controls(25.53,26.87)and(26.87,29.53)..(28.2,32.2)..controls(29.53,34.87)and(30.87,37.53)..(31.53,39.53)..controls(32.2,41.53)and(32.2,42.87)..(33.55,43.99)..controls(34.9,45.11)and(37.6,46.02)..(39.6,46.02)..controls(41.6,46.02)and(42.9,45.11)..(42.88,42.66)..controls(42.87,40.2)and(41.53,36.2)..(37.53,32.2)..controls(33.53,28.2)and(26.87,24.2)..(22.87,22.2)..controls(18.87,20.2)and(17.53,20.2)..(18.2,20.87)..controls(18.87,21.53)and(21.53,22.87)..(23.53,24.87)--cycle;
\draw[ipeheavier] (16.2,20.2)..controls(20.2,4.2)and(80.2,4.2)..(84.2,20.2);
\path[fill=pwDoorAny] (86.25,21.89)..controls(88.4,22.99)and(92.79,25.22)..(95.08,27.72)..controls(97.37,30.23)and(97.56,33.01)..(96.6,34.95)..controls(95.64,36.89)and(93.54,37.99)..(92.05,38.52)..controls(90.55,39.05)and(89.68,39)..(88.35,38.1)..controls(87.03,37.2)and(85.27,35.43)..(83.63,33.96)..controls(81.99,32.48)and(80.49,31.3)..(79.9,30.37)..controls(79.31,29.44)and(79.63,28.76)..(80.52,27.21)..controls(81.4,25.67)and(82.85,23.25)..(83.52,22.03)..controls(84.19,20.81)and(84.1,20.79)..(86.25,21.89)--cycle;
\path[fill=pwDoorAny] (2.87,26.2)..controls(0.2,29.53)and(0.2,34.87)..(3.07,36.71)..controls(5.93,38.54)and(11.66,36.89)..(15.17,35.04)..controls(18.69,33.19)and(19.99,31.15)..(20.46,29.31)..controls(20.92,27.47)and(20.56,25.83)..(19.71,24.35)..controls(18.87,22.87)and(17.53,21.53)..(16.87,20.87)..controls(16.2,20.2)and(16.2,20.2)..(13.53,20.87)..controls(10.87,21.53)and(5.53,22.87)..(2.87,26.2)--cycle;
\draw[ipeheavier] (16.12,20.48)..controls(16.2,52.2)and(84.2,52.2)..(84.2,20.2);
\node[pwpole] at (16.42,20.38) {};
\node[pwpole] at (84.07,20.56) {};
\node[ipel] at (4.12,12.48) {$p_{1}$};
\node[ipel] at (6.43,27.24) {${\sf D}$};
\node[ipel] at (85.6,28.15) {${\sf D}$};
\pwdisks{1.8}{32/40.63}
\node[ipel] at (88.87,16.58) {$p_{2}$};
\node[ipel] at (50.41,49.43) {${\sf S}$};
\node[ipel] at (30.73,46.17) {${\sf P}$};
\node[ipel] at (78.5,39.24) {${\sf S}$};
\node[ipel] at (15.67,40.32) {${\sf S}$};
\node[ipel] at (69.0,27.0) {${\sf P}$};
\path[fill=pwLock] (61.92,43.80)..controls(61.84,51.83)and(63.71,53.65)..(65.34,54.38)..controls(66.97,55.12)and(68.36,54.76)..(68.78,52.85)..controls(69.20,50.93)and(68.65,47.46)..(62.18,44.19);
\pwdisks{1.8}{61.67/43.18,18.5/30.05,81.49/30.44}
\node[ipel] at (64.63,56.78) {${\sf H}$};
\node[ipel] at (38.36,57.55) {${\sf H}$};
\pwdisks{1.8}{43.65/43.86,70.41/40.01}
\node[ipel] at (45.56,14.3) {${\sf S}$};
}
\pwdeffig{IA21aii}{%
\useasboundingbox (0,0) rectangle (99.16,57.21);
\path[fill=pwLock] (51.36,41.13)..controls(49.32,49.35)and(49.19,51.85)..(50.52,53.02)..controls(51.86,54.19)and(54.65,54.02)..(56.04,52.16)..controls(57.42,50.31)and(57.4,46.75)..(51.62,41.53);
\path[fill=pwSeq] (23.62,12.85)..controls(20.88,13.68)and(20.23,13.44)..(18.94,12.63)..controls(17.65,11.82)and(15.72,10.46)..(17.86,8.55)..controls(19.99,6.64)and(26.19,4.19)..(30.89,2.82)..controls(35.59,1.46)and(38.8,1.19)..(43.58,0.94)..controls(48.36,0.68)and(54.73,0.45)..(61.48,1.26)..controls(68.24,2.06)and(75.38,3.89)..(78.99,5.61)..controls(82.61,7.32)and(82.7,8.91)..(82.12,10.36)..controls(81.54,11.81)and(80.29,13.11)..(77.16,12.73)..controls(74.03,12.35)and(69.02,10.28)..(64.51,9.25)..controls(60.01,8.22)and(56.01,8.22)..(51.34,8.22)..controls(46.68,8.22)and(41.34,8.22)..(36.26,9.17)..controls(31.19,10.12)and(26.36,12.02)..(23.62,12.85)--cycle;
\path[fill=pwSeq] (76.84,35.86)..controls(78.13,35)and(79.74,33.2)..(80.44,32.1)..controls(81.13,31.01)and(80.91,30.61)..(80.21,29.82)..controls(79.51,29.03)and(78.34,27.84)..(76.73,28.19)..controls(75.12,28.54)and(73.07,30.42)..(72.48,32.07)..controls(71.89,33.72)and(72.76,35.14)..(73.67,35.89)..controls(74.59,36.63)and(75.55,36.72)..(76.84,35.86)--cycle;
\path[fill=pwSeq] (25.53,36.95)..controls(26.88,36.58)and(28.18,34.88)..(28.19,33.62)..controls(28.2,32.36)and(26.92,31.54)..(25.63,30.5)..controls(24.35,29.45)and(23.07,28.19)..(21.8,28.42)..controls(20.53,28.66)and(19.28,30.4)..(19.21,31.81)..controls(19.13,33.23)and(20.24,34.33)..(21.5,35.35)..controls(22.76,36.38)and(24.17,37.33)..(25.53,36.95)--cycle;
\path[fill=pwPencilFill] (75.27,24.95)..controls(72.65,27.83)and(70.42,30.74)..(70.26,33.28)..controls(70.1,35.82)and(72.01,38)..(68.32,40.07)..controls(64.62,42.15)and(55.31,44.12)..(53.06,41.05)..controls(50.81,37.98)and(55.61,29.87)..(62.01,24.5)..controls(68.42,19.13)and(76.43,16.48)..(80.35,15.57)..controls(84.26,14.66)and(84.09,15.49)..(82.49,17.34)..controls(80.9,19.18)and(77.89,22.06)..(75.27,24.95)--cycle;
\path[fill=pwPencilFill] (23.34,20.88)..controls(25.34,22.88)and(26.68,25.55)..(28.01,28.22)..controls(29.34,30.88)and(30.68,33.55)..(31.34,35.55)..controls(32.01,37.55)and(32.01,38.88)..(34.29,40.09)..controls(36.56,41.29)and(41.12,42.37)..(44.27,42.4)..controls(47.43,42.43)and(49.18,41.42)..(50.1,40.47)..controls(51.02,39.51)and(51.11,38.62)..(49.98,35.59)..controls(48.85,32.57)and(46.51,27.42)..(41.31,23.83)..controls(36.11,20.25)and(28.06,18.23)..(23.37,17.22)..controls(18.68,16.22)and(17.34,16.22)..(18.01,16.88)..controls(18.68,17.55)and(21.34,18.88)..(23.34,20.88)--cycle;
\draw[ipeheavier] (16.01,16.22)..controls(20.01,0.22)and(80.01,0.22)..(84.01,16.22);
\path[fill=pwDoorAny] (86.06,17.91)..controls(88.2,19.01)and(92.6,21.23)..(94.89,23.74)..controls(97.18,26.24)and(97.37,29.03)..(96.41,30.97)..controls(95.45,32.91)and(93.35,34.01)..(91.86,34.53)..controls(90.36,35.06)and(89.48,35.02)..(88.16,34.12)..controls(86.84,33.21)and(85.07,31.45)..(83.44,29.97)..controls(81.8,28.5)and(80.3,27.32)..(79.71,26.39)..controls(79.12,25.46)and(79.44,24.78)..(80.33,23.23)..controls(81.21,21.68)and(82.66,19.26)..(83.33,18.04)..controls(84,16.82)and(83.91,16.8)..(86.06,17.91)--cycle;
\path[fill=pwDoorAny] (2.68,22.22)..controls(0.01,25.55)and(0.01,30.88)..(2.87,32.72)..controls(5.74,34.56)and(11.47,32.9)..(14.98,31.06)..controls(18.5,29.21)and(19.8,27.16)..(20.26,25.32)..controls(20.73,23.49)and(20.37,21.85)..(19.52,20.37)..controls(18.68,18.88)and(17.34,17.55)..(16.68,16.88)..controls(16.01,16.22)and(16.01,16.22)..(13.34,16.88)..controls(10.68,17.55)and(5.34,18.88)..(2.68,22.22)--cycle;
\draw[ipeheavier] (15.93,16.5)..controls(16.01,48.22)and(84.01,48.22)..(84.01,16.22);
\node[pwpole] at (16.23,16.39) {};
\node[pwpole] at (83.88,16.58) {};
\node[ipel] at (3.93,8.5) {$p_{1}$};
\node[ipel] at (6.24,23.26) {${\sf D}$};
\node[ipel] at (85.41,24.16) {${\sf D}$};
\pwdisks{1.8}{31.81/36.65}
\node[ipel] at (88.68,12.59) {$p_{2}$};
\pwdisks{1.8}{18.31/26.07,81.3/26.45}
\node[ipel] at (78.31,35.25) {${\sf S}$};
\node[ipel] at (15.47,36.34) {${\sf S}$};
\pwdisks{1.8}{70.22/36.03,51.35/40.35}
\node[ipel] at (44.45,8.34) {${\sf S}$};
\node[ipel] at (58.28,49.29) {${\sf H}$};
\node[ipel] at (33.54,25.17) {${\sf P}$};
\node[ipel] at (60.89,27.5) {${\sf P}$};}
\pwdeffig{IA21b}{%
\useasboundingbox (0,0) rectangle (328.4,64.4);
\begin{scope}[shift={(46.93,-6.61)}]\path[fill=pwLock] (143.58,41.95)..controls(137.58,53.37)and(141.49,54.22)..(143.7,54.17)..controls(145.91,54.13)and(146.41,53.19)..(146.53,52.06)..controls(146.64,50.94)and(146.37,49.63)..(143.84,42.34);\end{scope}
\begin{scope}[shift={(46.93,-6.61)}]\begin{scope}[rotate around={150:(260,40.63)}]\path[fill=pwLock] (259.58,41.89)..controls(253.58,53.31)and(257.5,54.15)..(259.71,54.11)..controls(261.92,54.06)and(262.42,53.12)..(262.53,52)..controls(262.65,50.87)and(262.38,49.56)..(259.84,42.28);\end{scope}\end{scope}
\node[ipel] at (296.8,24.6) {${\sf H}$};
\begin{scope}[shift={(37.36,-0.18)}]\path[fill=pwLock] (31.52,41.65)..controls(25.52,53.07)and(29.43,53.92)..(31.64,53.87)..controls(33.85,53.82)and(34.35,52.88)..(34.47,51.76)..controls(34.58,50.64)and(34.31,49.33)..(31.78,42.04);\end{scope}
\path[fill=pwCat] (305.49,43.48)--(301.56,51.47)--(305.85,58.08)--(309.76,51.21)--cycle;
\node[ipel] at (313.2,49.47) {${\sf R}_{1}$};
\path[fill=pwLateral] (312.28,20.5)..controls(312.67,21.22)and(313.49,22.73)..(313.51,24.34)..controls(313.54,25.95)and(312.78,27.67)..(311.63,29.3)..controls(310.48,30.93)and(308.95,32.48)..(308.07,33.21)..controls(307.19,33.95)and(306.97,33.87)..(306.77,32.95)..controls(306.57,32.04)and(306.39,30.29)..(306.54,28.57)..controls(306.7,26.85)and(307.19,25.15)..(308.15,23.72)..controls(309.1,22.28)and(310.51,21.11)..(311.21,20.49)..controls(311.9,19.86)and(311.88,19.79)..(312.28,20.5)--cycle;
\path[fill=pwLateral] (196.29,20.93)..controls(196.69,21.65)and(197.5,23.16)..(197.52,24.77)..controls(197.55,26.38)and(196.79,28.09)..(195.64,29.73)..controls(194.49,31.36)and(192.96,32.91)..(192.08,33.64)..controls(191.21,34.38)and(190.98,34.29)..(190.78,33.38)..controls(190.58,32.47)and(190.4,30.72)..(190.55,29)..controls(190.71,27.28)and(191.2,25.58)..(192.16,24.14)..controls(193.11,22.71)and(194.52,21.54)..(195.22,20.91)..controls(195.91,20.29)and(195.89,20.22)..(196.29,20.93)--cycle;
\path[fill=pwSeq] (75.52,43.01)..controls(76.78,42.93)and(78.44,41.42)..(78.73,39.97)..controls(79.02,38.52)and(77.93,37.13)..(77.05,35.82)..controls(76.17,34.51)and(75.5,33.28)..(74.27,33.43)..controls(73.05,33.58)and(71.28,35.12)..(70.9,36.52)..controls(70.52,37.92)and(71.54,39.18)..(72.48,40.48)..controls(73.41,41.77)and(74.26,43.1)..(75.52,43.01)--cycle;
\path[fill=pwSeq] (26.2,15.53)..controls(24.2,16.2)and(24.2,16.2)..(22.87,14.87)..controls(21.53,13.53)and(18.87,10.87)..(20.2,8.87)..controls(21.53,6.87)and(26.87,5.53)..(30.87,4.87)..controls(34.87,4.2)and(37.53,4.2)..(40.87,4.2)..controls(44.2,4.2)and(48.2,4.2)..(52.87,4.2)..controls(57.53,4.2)and(62.87,4.2)..(67.53,5.53)..controls(72.2,6.87)and(76.2,9.53)..(77.53,11.53)..controls(78.87,13.53)and(77.53,14.87)..(74.87,14.87)..controls(72.2,14.87)and(68.2,13.53)..(64.2,12.87)..controls(60.2,12.2)and(56.2,12.2)..(51.53,12.2)..controls(46.87,12.2)and(41.53,12.2)..(36.87,12.87)..controls(32.2,13.53)and(28.2,14.87)..(26.2,15.53)--cycle;
\path[fill=pwPencilFill] (23.53,24.87)..controls(25.53,26.87)and(26.87,29.53)..(28.2,32.2)..controls(29.53,34.87)and(30.87,37.53)..(31.53,39.53)..controls(32.2,41.53)and(32.2,42.87)..(34.7,44.02)..controls(37.2,45.17)and(42.2,46.13)..(47.15,46.47)..controls(52.11,46.82)and(57.02,46.54)..(61.34,45.27)..controls(65.65,44)and(69.36,41.74)..(68.7,40.38)..controls(68.04,39.01)and(63.02,38.54)..(54.2,35.33)..controls(45.39,32.11)and(32.8,26.16)..(25.83,23.18)..controls(18.87,20.2)and(17.53,20.2)..(18.2,20.87)..controls(18.87,21.53)and(21.53,22.87)..(23.53,24.87)--cycle;
\path[fill=pwSeq] (25.72,40.94)..controls(27.07,40.57)and(28.38,38.87)..(28.38,37.61)..controls(28.39,36.35)and(27.11,35.52)..(25.82,34.48)..controls(24.54,33.43)and(23.26,32.17)..(21.99,32.41)..controls(20.72,32.64)and(19.47,34.38)..(19.4,35.8)..controls(19.33,37.22)and(20.43,38.31)..(21.69,39.34)..controls(22.95,40.36)and(24.36,41.31)..(25.72,40.94)--cycle;
\draw[ipeheavier] (16.2,20.2)..controls(20.2,4.2)and(80.2,4.2)..(84.2,20.2);
\path[fill=pwDoorAny] (86.25,21.89)..controls(88.4,22.99)and(92.79,25.22)..(95.08,27.72)..controls(97.37,30.23)and(97.56,33.01)..(96.6,34.95)..controls(95.64,36.89)and(93.54,37.99)..(91.5,38.97)..controls(89.47,39.94)and(87.5,40.8)..(85.88,40.67)..controls(84.26,40.55)and(82.98,39.45)..(81.75,38.17)..controls(80.52,36.89)and(79.33,35.44)..(78.46,33.91)..controls(77.6,32.38)and(77.05,30.78)..(78.07,28.59)..controls(79.1,26.39)and(81.69,23.61)..(82.94,22.21)..controls(84.19,20.81)and(84.1,20.79)..(86.25,21.89)--cycle;
\path[fill=pwDoorAny] (2.87,26.2)..controls(0.2,29.53)and(0.2,34.87)..(3.07,36.71)..controls(5.93,38.54)and(11.66,36.89)..(15.17,35.04)..controls(18.69,33.19)and(19.99,31.15)..(20.46,29.31)..controls(20.92,27.47)and(20.56,25.83)..(19.71,24.35)..controls(18.87,22.87)and(17.53,21.53)..(16.87,20.87)..controls(16.2,20.2)and(16.2,20.2)..(13.53,20.87)..controls(10.87,21.53)and(5.53,22.87)..(2.87,26.2)--cycle;
\draw[ipeheavier] (16.12,20.48)..controls(16.2,52.2)and(84.2,52.2)..(84.2,20.2);
\node[pwpole] at (16.42,20.38) {};
\node[pwpole] at (84.07,20.56) {};
\node[ipel] at (4.12,12.48) {$p_{1}$};
\node[ipel] at (6.43,27.24) {${\sf D}$};
\node[ipel] at (85.61,28.15) {${\sf D}$};
\pwdisks{1.8}{32/40.63}
\node[ipel] at (88.87,16.58) {$p_{2}$};
\pwdisks{1.8}{18.5/30.05}
\node[ipel] at (15.67,40.32) {${\sf S}$};
\node[ipel] at (44.64,12.33) {${\sf S}$};
\pwdisks{1.8}{69.36/40.45}
\node[ipel] at (47.18,48.58) {${\sf P}$};
\pwdisks{1.8}{79.2/34.04}
\node[ipel] at (79.12,41.61) {${\sf S}$};
\path[fill=pwSeq] (138.2,15.53)..controls(136.2,16.2)and(136.2,16.2)..(134.87,14.87)..controls(133.53,13.53)and(130.87,10.87)..(132.2,8.87)..controls(133.53,6.87)and(138.87,5.53)..(142.87,4.87)..controls(146.87,4.2)and(149.53,4.2)..(152.87,4.2)..controls(156.2,4.2)and(160.2,4.2)..(164.87,4.2)..controls(169.53,4.2)and(174.87,4.2)..(179.53,5.53)..controls(184.2,6.87)and(188.2,9.53)..(189.53,11.53)..controls(190.87,13.53)and(189.53,14.87)..(186.87,14.87)..controls(184.2,14.87)and(180.2,13.53)..(176.2,12.87)..controls(172.2,12.2)and(168.2,12.2)..(163.53,12.2)..controls(158.87,12.2)and(153.53,12.2)..(148.87,12.87)..controls(144.2,13.53)and(140.2,14.87)..(138.2,15.53)--cycle;
\path[fill=pwPencilFill] (135.53,24.87)..controls(137.53,26.87)and(138.87,29.53)..(140.2,32.2)..controls(141.53,34.87)and(142.87,37.53)..(143.53,39.53)..controls(144.2,41.53)and(144.2,42.87)..(146.7,44.02)..controls(149.2,45.17)and(154.2,46.13)..(159.72,46.47)..controls(165.25,46.8)and(171.3,46.51)..(177.76,43.93)..controls(184.21,41.35)and(191.07,36.47)..(191.17,34.42)..controls(191.28,32.37)and(184.63,33.13)..(173.67,31.23)..controls(162.72,29.33)and(147.46,24.77)..(139.16,22.48)..controls(130.87,20.2)and(129.53,20.2)..(130.2,20.87)..controls(130.87,21.53)and(133.53,22.87)..(135.53,24.87)--cycle;
\path[fill=pwSeq] (137.72,40.94)..controls(139.07,40.57)and(140.38,38.87)..(140.38,37.61)..controls(140.39,36.35)and(139.11,35.52)..(137.82,34.48)..controls(136.54,33.43)and(135.26,32.17)..(133.99,32.41)..controls(132.72,32.64)and(131.47,34.38)..(131.4,35.8)..controls(131.33,37.22)and(132.43,38.31)..(133.69,39.34)..controls(134.95,40.36)and(136.36,41.31)..(137.72,40.94)--cycle;
\draw[ipeheavier] (128.2,20.2)..controls(132.2,4.2)and(192.2,4.2)..(196.2,20.2);
\path[fill=pwDoorAny] (114.87,26.2)..controls(112.2,29.53)and(112.2,34.87)..(115.07,36.71)..controls(117.93,38.54)and(123.66,36.89)..(127.17,35.04)..controls(130.69,33.19)and(131.99,31.15)..(132.46,29.31)..controls(132.92,27.47)and(132.56,25.83)..(131.71,24.35)..controls(130.87,22.87)and(129.53,21.53)..(128.87,20.87)..controls(128.2,20.2)and(128.2,20.2)..(125.53,20.87)..controls(122.87,21.53)and(117.53,22.87)..(114.87,26.2)--cycle;
\draw[ipeheavier] (128.12,20.48)..controls(128.2,52.2)and(196.2,52.2)..(196.2,20.2);
\node[pwpole] at (128.42,20.38) {};
\node[pwpole] at (196.07,20.56) {};
\node[ipel] at (116.12,12.48) {$p_{1}$};
\node[ipel] at (118.43,27.24) {${\sf D}$};
\pwdisks{1.8}{144/40.63}
\node[ipel] at (200.87,16.58) {$p_{2}$};
\pwdisks{1.8}{130.5/30.05}
\node[ipel] at (127.67,40.32) {${\sf S}$};
\node[ipel] at (159.18,48.58) {${\sf P}$};
\pwdisks{1.8}{190.93/34.02}
\node[ipel] at (161.19,14.12) {${\sf S}$};
\path[fill=pwSeq] (254.2,15.53)..controls(252.2,16.2)and(252.2,16.2)..(250.87,14.87)..controls(249.53,13.53)and(246.87,10.87)..(248.2,8.87)..controls(249.53,6.87)and(254.87,5.53)..(258.87,4.87)..controls(262.87,4.2)and(265.53,4.2)..(268.87,4.2)..controls(272.2,4.2)and(276.2,4.2)..(280.87,4.2)..controls(285.53,4.2)and(290.87,4.2)..(295.53,5.53)..controls(300.2,6.87)and(304.2,9.53)..(305.53,11.53)..controls(306.87,13.53)and(305.53,14.87)..(302.87,14.87)..controls(300.2,14.87)and(296.2,13.53)..(292.2,12.87)..controls(288.2,12.2)and(284.2,12.2)..(279.53,12.2)..controls(274.87,12.2)and(269.53,12.2)..(264.87,12.87)..controls(260.2,13.53)and(256.2,14.87)..(254.2,15.53)--cycle;
\path[fill=pwPencilFill] (251.53,24.87)..controls(253.53,26.87)and(254.87,29.53)..(256.2,32.2)..controls(257.53,34.87)and(258.87,37.53)..(259.53,39.53)..controls(260.2,41.53)and(260.2,42.87)..(262.7,44.02)..controls(265.2,45.17)and(270.2,46.13)..(275.72,46.47)..controls(281.25,46.8)and(287.3,46.51)..(293.76,43.93)..controls(300.21,41.35)and(307.07,36.47)..(307.17,34.42)..controls(307.28,32.37)and(300.63,33.13)..(289.67,31.23)..controls(278.72,29.33)and(263.46,24.77)..(255.16,22.48)..controls(246.87,20.2)and(245.53,20.2)..(246.2,20.87)..controls(246.87,21.53)and(249.53,22.87)..(251.53,24.87)--cycle;
\path[fill=pwSeq] (253.72,40.94)..controls(255.07,40.57)and(256.38,38.87)..(256.38,37.61)..controls(256.39,36.35)and(255.11,35.52)..(253.82,34.48)..controls(252.54,33.43)and(251.26,32.17)..(249.99,32.41)..controls(248.72,32.64)and(247.47,34.38)..(247.4,35.8)..controls(247.33,37.22)and(248.43,38.31)..(249.69,39.34)..controls(250.95,40.36)and(252.36,41.31)..(253.72,40.94)--cycle;
\draw[ipeheavier] (244.2,20.2)..controls(248.2,4.2)and(308.2,4.2)..(312.2,20.2);
\path[fill=pwDoorAny] (230.87,26.2)..controls(228.2,29.53)and(228.2,34.87)..(231.07,36.71)..controls(233.93,38.54)and(239.66,36.89)..(243.18,35.04)..controls(246.69,33.19)and(247.99,31.15)..(248.46,29.31)..controls(248.92,27.47)and(248.56,25.83)..(247.71,24.35)..controls(246.87,22.87)and(245.53,21.53)..(244.87,20.87)..controls(244.2,20.2)and(244.2,20.2)..(241.53,20.87)..controls(238.87,21.53)and(233.53,22.87)..(230.87,26.2)--cycle;
\draw[ipeheavier] (244.12,20.48)..controls(244.2,52.2)and(312.2,52.2)..(312.2,20.2);
\node[pwpole] at (244.42,20.38) {};
\node[pwpole] at (312.07,20.56) {};
\node[ipel] at (232.12,12.48) {$p_{1}$};
\node[ipel] at (234.43,27.24) {${\sf D}$};
\pwdisks{1.8}{260/40.63}
\node[ipel] at (316.87,16.58) {$p_{2}$};
\pwdisks{1.8}{246.5/30.05}
\node[ipel] at (243.67,40.32) {${\sf S}$};
\node[ipel] at (275.18,48.58) {${\sf P}$};
\pwdisks{1.8}{306.93/34.02}
\node[ipel] at (277.19,14.12) {${\sf S}$};
\draw[ipeheavier] (307.17,33.86)--(306.02,40.83);
\pwdisks{1.8}{305.64/42.49}
\node[ipel] at (313.49,29.84) {${\sf L}$};
\node[ipel] at (198.13,30.31) {${\sf L}$};
\node[ipel] at (72.63,50.19) {${\sf H}$};
\node[ipel] at (194.26,44.06) {${\sf H}$};}
\pwdeffig{IA22a}{%
\useasboundingbox (0,0) rectangle (152.4,44.4);
\path[fill=pwSeq] (96.68,14.3)..controls(93.34,13.63)and(92.16,9.3)..(95.27,6.29)..controls(98.38,3.29)and(105.77,1.61)..(113.1,2.28)..controls(120.44,2.95)and(127.71,5.96)..(130.01,9.46)..controls(132.32,12.97)and(129.65,16.97)..(125.65,16.97)..controls(121.65,16.97)and(116.32,12.97)..(110.91,12.47)..controls(105.5,11.97)and(100.01,14.97)..(96.68,14.3)--cycle;
\path[fill=pwSeq] (20.68,14.3)..controls(17.34,13.63)and(16.16,9.3)..(19.27,6.29)..controls(22.38,3.29)and(29.77,1.61)..(37.1,2.28)..controls(44.44,2.95)and(51.71,5.96)..(54.01,9.46)..controls(56.32,12.97)and(53.65,16.97)..(49.65,16.97)..controls(45.65,16.97)and(40.32,12.97)..(34.91,12.47)..controls(29.5,11.97)and(24.01,14.97)..(20.68,14.3)--cycle;
\path[fill=pwDCat] (38.37,24.91)--(30.84,40.93)--(45.91,40.93)--cycle;
\node[ipel] at (45.31,29.21) {${\sf Z}^*$};
\path[fill=pwCat] (111.05,25.17)--(104.6,36.59)--(111.05,42.3)--(117.5,36.59)--cycle;
\draw[ipeheavier] (14.98,16.97)--(38.41,24.73)--(58.98,16.97);
\draw[ipeheavier] (14.98,16.97)..controls(18.98,0.97)and(58.98,8.97)..(58.98,16.97);
\node[pwpole] at (15.21,17.14) {};
\node[ipel] at (2.9,9.25) {$p_{1}$};
\node[pwpole] at (58.86,17.33) {};
\node[ipel] at (63.65,13.34) {$p_{2}$};
\draw[ipeheavier] (90.98,16.97)--(110.98,24.97)--(134.98,16.97);
\draw[ipeheavier] (90.98,16.97)..controls(94.98,0.97)and(134.98,8.97)..(134.98,16.97);
\node[pwpole] at (91.21,17.14) {};
\node[ipel] at (78.9,9.25) {$p_{1}$};
\node[pwpole] at (134.86,17.33) {};
\node[ipel] at (139.65,13.34) {$p_{2}$};
\pwdisks{1.8}{110.98/24.97}
\node[ipel] at (119.4,28.24) {${\sf R}_{2}$};
\pwdisks{1.8}{38.31/24.84}
\node[ipel] at (31.59,9.95) {${\sf S}$};
\node[ipel] at (108.32,9.58) {${\sf S}$};}
\pwdeffig{IA22bi}{%
\useasboundingbox (0,0) rectangle (160.4,48.4);
\path[fill=pwSeq] (96.68,14.3)..controls(93.34,13.63)and(92.16,9.3)..(95.27,6.29)..controls(98.38,3.29)and(105.77,1.61)..(113.1,2.28)..controls(120.44,2.95)and(127.71,5.96)..(130.01,9.46)..controls(132.32,12.97)and(129.65,16.97)..(125.65,16.97)..controls(121.65,16.97)and(116.32,12.97)..(110.91,12.47)..controls(105.5,11.97)and(100.01,14.97)..(96.68,14.3)--cycle;
\path[fill=pwSeq] (20.68,14.3)..controls(17.34,13.63)and(16.16,9.3)..(19.27,6.29)..controls(22.38,3.29)and(29.77,1.61)..(37.1,2.28)..controls(44.44,2.95)and(51.71,5.96)..(54.01,9.46)..controls(56.32,12.97)and(53.65,16.97)..(49.65,16.97)..controls(45.65,16.97)and(40.32,12.97)..(34.91,12.47)..controls(29.5,11.97)and(24.01,14.97)..(20.68,14.3)--cycle;
\draw[ipeheavier] (14.98,16.97)--(28.2,24.2)--(48.2,24.2)--(58.98,16.97);
\draw[ipeheavier] (14.98,16.97)..controls(18.98,0.97)and(58.98,8.97)..(58.98,16.97);
\node[pwpole] at (15.21,17.14) {};
\node[ipel] at (2.9,9.25) {$p_{1}$};
\node[ipel] at (63.65,13.34) {$p_{2}$};
\draw[ipeheavier] (90.98,16.97)..controls(94.98,0.97)and(134.98,8.97)..(134.98,16.97);
\node[ipel] at (78.9,9.25) {$p_{1}$};
\node[ipel] at (139.65,13.34) {$p_{2}$};
\node[ipel] at (88.92,33.06) {${\sf H}_1$};
\node[ipel] at (31.39,10.61) {${\sf S}$};
\node[ipel] at (108.77,10.36) {${\sf S}$};
\path[fill=pwCat] (28.18,24.53)--(21.73,35.95)--(28.18,41.67)--(34.63,35.95)--cycle;
\node[ipel] at (8.95,31.91) {${\sf R}_{2}$};
\pwdisks{1.8}{28.23/24.38}
\path[fill=pwCat] (48.57,24.34)--(42.12,35.76)--(48.57,41.48)--(55.02,35.76)--cycle;
\pwdisks{1.8}{48.35/24.27}
\node[pwpole] at (58.86,17.33) {};
\node[ipel] at (56.39,32.86) {${\sf R}_{2}$};
\draw[ipeheavier] (91.03,17.17)--(104.25,24.4)--(124.25,24.4)--(135.03,17.17);
\node[pwpole] at (134.86,17.33) {};
\node[pwpole] at (91.21,17.14) {};
\node[ipel] at (131.5,34.46) {${\sf R}_{2}$};
\path[fill=pwCat] (124.23,24.49)--(117.78,35.91)--(124.23,41.63)--(130.68,35.91)--cycle;
\pwdisks{1.8}{124.05/24.62}
\path[fill=pwLock] (104.25,24.15)..controls(98.25,35.57)and(102.16,36.42)..(104.37,36.37)..controls(106.58,36.32)and(107.08,35.38)..(107.2,34.26)..controls(107.31,33.14)and(107.04,31.83)..(104.51,24.54);
\pwdisks{1.8}{104.37/24.37}}
\pwdeffig{IA22biix}{%
\useasboundingbox (0,0) rectangle (76.4,44.4);
\path[fill=pwSeq] (20.68,14.3)..controls(17.34,13.63)and(16.16,9.3)..(19.27,6.29)..controls(22.38,3.29)and(29.77,1.61)..(37.1,2.28)..controls(44.44,2.95)and(51.71,5.96)..(54.01,9.46)..controls(56.32,12.97)and(53.65,16.97)..(49.65,16.97)..controls(45.65,16.97)and(40.32,12.97)..(34.91,12.47)..controls(29.5,11.97)and(24.01,14.97)..(20.68,14.3)--cycle;
\path[fill=pwDCat] (48.23,24.62)--(40.69,40.63)--(55.76,40.63)--cycle;
\draw[ipeheavier] (47.44,25.14)--(57.71,18.09);
\path[fill=pwLateral] (15.11,18.59)..controls(15.56,19.95)and(16.48,22.67)..(20.63,24.19)..controls(24.78,25.71)and(32.17,26.03)..(36.7,26.42)..controls(41.23,26.81)and(42.9,27.26)..(44.34,26.74)..controls(45.78,26.21)and(47,24.71)..(47.61,23.96)..controls(48.22,23.21)and(48.22,23.21)..(46.71,22.19)..controls(45.19,21.17)and(42.16,19.13)..(38.69,18.16)..controls(35.22,17.18)and(31.31,17.27)..(27.23,17.29)..controls(23.15,17.32)and(18.9,17.27)..(16.78,17.25)..controls(14.65,17.23)and(14.65,17.23)..(15.11,18.59)--cycle;
\draw[ipeheavier] (14.98,16.97)..controls(18.98,0.97)and(58.98,8.97)..(58.98,16.97);
\node[pwpole] at (15.21,17.14) {};
\node[ipel] at (2.9,9.25) {$p_{1}$};
\node[pwpole] at (58.86,17.33) {};
\node[ipel] at (63.65,13.34) {$p_{2}$};
\pwdisks{1.8}{48.05/24.62}
\node[ipel] at (55.31,30.15) {${\sf Z}$};
\node[ipel] at (40.33,10.82) {${\sf S}$};
\draw[ipeheavier] (17,19.08)..controls(27.31,21.62)and(37.9,23.4)..(48.78,24.42);
\pwdisks{1.8}{31.35/21.9}
\node[ipel] at (18.42,28.67) {${\sf L}^*$};}
\pwdeffig{IA22biixx}{%
\useasboundingbox (0,0) rectangle (152.4,44.4);
\path[fill=pwSeq] (96.68,14.3)..controls(93.34,13.63)and(92.16,9.3)..(95.27,6.29)..controls(98.38,3.29)and(105.77,1.61)..(113.1,2.28)..controls(120.44,2.95)and(127.71,5.96)..(130.01,9.46)..controls(132.32,12.97)and(129.65,16.97)..(125.65,16.97)..controls(121.65,16.97)and(116.32,12.97)..(110.91,12.47)..controls(105.5,11.97)and(100.01,14.97)..(96.68,14.3)--cycle;
\path[fill=pwSeq] (20.68,14.3)..controls(17.34,13.63)and(16.16,9.3)..(19.27,6.29)..controls(22.38,3.29)and(29.77,1.61)..(37.1,2.28)..controls(44.44,2.95)and(51.71,5.96)..(54.01,9.46)..controls(56.32,12.97)and(53.65,16.97)..(49.65,16.97)..controls(45.65,16.97)and(40.32,12.97)..(34.91,12.47)..controls(29.5,11.97)and(24.01,14.97)..(20.68,14.3)--cycle;
\path[fill=pwDCat] (124.23,24.62)--(116.69,40.63)--(131.76,40.63)--cycle;
\path[fill=pwCat] (48.22,24.01)--(41.77,35.43)--(48.22,41.15)--(54.66,35.43)--cycle;
\node[ipel] at (56.39,32.86) {${\sf R}_2$};
\draw[ipeheavier] (91.03,17.17)--(104.25,24.4)--(124.25,24.4)--(135.03,17.17);
\draw[ipeheavier] (14.98,16.97)--(28.2,24.2)--(48.2,24.2)--(58.98,16.97);
\draw[ipeheavier] (14.98,16.97)..controls(18.98,0.97)and(58.98,8.97)..(58.98,16.97);
\node[pwpole] at (15.21,17.14) {};
\node[ipel] at (2.9,9.25) {$p_{1}$};
\node[pwpole] at (58.86,17.33) {};
\node[ipel] at (63.65,13.34) {$p_{2}$};
\draw[ipeheavier] (90.98,16.97)..controls(94.98,0.97)and(134.98,8.97)..(134.98,16.97);
\node[pwpole] at (91.21,17.14) {};
\node[ipel] at (78.9,9.25) {$p_{1}$};
\node[pwpole] at (134.86,17.33) {};
\node[ipel] at (139.65,13.34) {$p_{2}$};
\pwdisks{1.8}{28.23/24.38,48.35/24.27,104.37/24.37,124.05/24.62}
\node[ipel] at (23.13,27.94) {$x$};
\node[ipel] at (94.76,25.81) {$x$};
\node[ipel] at (131.31,30.15) {${\sf Z}^{*}$};
\node[ipel] at (32.61,9.66) {${\sf S}$};
\node[ipel] at (109,9.84) {${\sf S}$};}
\pwdeffig{IA22ciix}{%
\useasboundingbox (0,0) rectangle (152.4,44.4);
\path[fill=pwSeq] (20.68,14.3)..controls(17.34,13.63)and(16.16,9.3)..(19.27,6.29)..controls(22.38,3.29)and(29.77,1.61)..(37.1,2.28)..controls(44.44,2.95)and(51.71,5.96)..(54.01,9.46)..controls(56.32,12.97)and(53.65,16.97)..(49.65,16.97)..controls(45.65,16.97)and(40.32,12.97)..(34.91,12.47)..controls(29.5,11.97)and(24.01,14.97)..(20.68,14.3)--cycle;
\path[fill=pwSeq] (95.3,13.53)..controls(91.97,12.86)and(90.79,8.53)..(93.9,5.52)..controls(97,2.52)and(104.4,0.84)..(111.73,1.51)..controls(119.06,2.17)and(126.34,5.18)..(128.64,8.69)..controls(130.94,12.19)and(128.28,16.19)..(124.28,16.19)..controls(120.28,16.19)and(114.94,12.19)..(109.53,11.69)..controls(104.12,11.19)and(98.63,14.19)..(95.3,13.53)--cycle;
\path[fill=pwDCat] (115.13,27.02)--(107.6,43.04)--(122.67,43.04)--cycle;
\path[fill=pwCat] (40.02,28.43)--(33.87,38.13)--(40.38,43.03)--(45.75,37.52)--cycle;
\node[ipel] at (91.41,25.71) {$x$};
\draw[ipeheavier] (14.98,16.97)--(24.2,24.2)--(40.2,28.2)--(52.2,24.2)--(58.98,16.97);
\draw[ipeheavier] (14.98,16.97)..controls(18.98,0.97)and(58.98,8.97)..(58.98,16.97);
\node[pwpole] at (15.21,17.14) {};
\node[ipel] at (2.9,9.25) {$p_{1}$};
\node[pwpole] at (58.86,17.33) {};
\node[ipel] at (63.65,13.34) {$p_{2}$};
\pwdisks{1.8}{24.23/24.38,40.23/28.38,52.23/24.38}
\draw[ipeheavier] (89.61,16.19)--(98.83,23.43)--(114.83,27.43)--(126.83,23.43)--(133.61,16.19);
\draw[ipeheavier] (89.61,16.19)..controls(93.61,0.19)and(133.61,8.19)..(133.61,16.19);
\node[pwpole] at (89.83,16.37) {};
\node[ipel] at (77.53,8.47) {$p_{1}$};
\node[pwpole] at (133.48,16.55) {};
\node[ipel] at (138.28,12.57) {$p_{2}$};
\pwdisks{1.8}{98.85/23.61,114.85/27.61,126.85/23.61}
\node[ipel] at (15.82,27.99) {$x$};
\node[ipel] at (123.41,34.62) {${\sf Z}^*$};
\node[ipel] at (47.73,34.43) {${\sf R}_{2}$};
\node[ipel] at (55.87,24.11) {$x$};
\node[ipel] at (130.86,22.99) {$x$};
\node[ipel] at (31.93,10.5) {${\sf S}$};
\node[ipel] at (106.54,9.42) {${\sf S}$};}
\pwdeffig{IA22ciixx}{%
\useasboundingbox (0,0) rectangle (72.23,42.51);
\path[fill=pwSeq] (18.77,12.8)..controls(15.44,12.13)and(14.26,7.8)..(17.37,4.79)..controls(20.47,1.79)and(27.87,0.11)..(35.2,0.78)..controls(42.53,1.44)and(49.81,4.45)..(52.11,7.96)..controls(54.41,11.46)and(51.75,15.46)..(47.75,15.46)..controls(43.75,15.46)and(38.41,11.46)..(33,10.96)..controls(27.59,10.46)and(22.11,13.46)..(18.77,12.8)--cycle;
\draw[ipeheavier] (38.05,27.25)--(50.33,22.58)--(56.86,15.8);
\path[fill=pwLateral] (13.46,16.74)..controls(13.87,17.98)and(14.97,20.03)..(16.95,21.95)..controls(18.93,23.86)and(21.81,25.65)..(24.65,27.03)..controls(27.48,28.42)and(30.29,29.41)..(32.7,29.38)..controls(35.11,29.35)and(37.13,28.3)..(37.25,27.18)..controls(37.37,26.06)and(35.6,24.88)..(33.66,23.97)..controls(31.73,23.06)and(29.62,22.42)..(27.93,21.83)..controls(26.24,21.23)and(24.97,20.68)..(22.64,19.49)..controls(20.32,18.3)and(16.94,16.48)..(15.12,15.78)..controls(13.31,15.08)and(13.04,15.51)..(13.46,16.74)--cycle;
\path[fill=pwDCat] (38.6,26.29)--(31.07,42.31)--(46.14,42.31)--cycle;
\draw[ipeheavier] (13.08,15.46)..controls(17.08,-0.54)and(57.08,7.46)..(57.08,15.46);
\node[ipel] at (1,7.74) {$p_{1}$};
\node[pwpole] at (56.96,15.82) {};
\node[ipel] at (61.75,11.84) {$p_{2}$};
\pwdisks{1.8}{38.32/26.88,50.32/22.88}
\node[ipel] at (46.88,33.89) {${\sf Z}$};
\node[ipel] at (54.33,22.26) {$x$};
\node[ipel] at (13.44,25.27) {${\sf L}^{*}$};
\node[ipel] at (29.76,9.17) {${\sf S}$};
\draw[ipeheavier] (13.3,15.93)--(25.42,23.74)--(38.32,26.79);
\node[pwpole] at (13.32,15.80) {};
\pwdisks{1.8}{25.51/23.76}}
\pwdeffig{IA22ciixxx}{%
\useasboundingbox (0,0) rectangle (72.23,42.51);
\path[fill=pwSeq] (18.77,12.8)..controls(15.44,12.13)and(14.26,7.8)..(17.37,4.79)..controls(20.47,1.79)and(27.87,0.11)..(35.2,0.78)..controls(42.53,1.44)and(49.81,4.45)..(52.11,7.96)..controls(54.41,11.46)and(51.75,15.46)..(47.75,15.46)..controls(43.75,15.46)and(38.41,11.46)..(33,10.96)..controls(27.59,10.46)and(22.11,13.46)..(18.77,12.8)--cycle;
\path[fill=pwLateral] (56.63,17.1)..controls(56.34,18.23)and(55.75,20.5)..(54.19,22.32)..controls(52.62,24.14)and(50.09,25.51)..(47.32,26.2)..controls(44.55,26.89)and(41.54,26.88)..(39.94,26.89)..controls(38.35,26.89)and(38.16,26.91)..(38.76,26.06)..controls(39.36,25.21)and(40.75,23.49)..(42.79,21.87)..controls(44.83,20.24)and(47.51,18.7)..(49.98,17.73)..controls(52.44,16.76)and(54.68,16.36)..(55.81,16.16)..controls(56.93,15.97)and(56.93,15.97)..(56.63,17.1)--cycle;
\path[fill=pwLateral] (13.46,16.74)..controls(13.87,17.98)and(14.97,20.03)..(16.95,21.95)..controls(18.93,23.86)and(21.81,25.65)..(24.65,27.03)..controls(27.48,28.42)and(30.29,29.41)..(32.7,29.38)..controls(35.11,29.35)and(37.13,28.3)..(37.25,27.18)..controls(37.37,26.06)and(35.6,24.88)..(33.66,23.97)..controls(31.73,23.06)and(29.62,22.42)..(27.93,21.83)..controls(26.24,21.23)and(24.97,20.68)..(22.64,19.49)..controls(20.32,18.3)and(16.94,16.48)..(15.12,15.78)..controls(13.31,15.08)and(13.04,15.51)..(13.46,16.74)--cycle;
\path[fill=pwDCat] (38.6,26.29)--(31.07,42.31)--(46.14,42.31)--cycle;
\draw[ipeheavier] (13.08,15.46)..controls(17.08,-0.54)and(57.08,7.46)..(57.08,15.46);
\node[pwpole] at (13.30,15.64) {};
\node[ipel] at (1,7.74) {$p_{1}$};
\node[pwpole] at (56.96,15.82) {};
\node[ipel] at (61.75,11.84) {$p_{2}$};
\pwdisks{1.8}{38.32/26.88}
\node[ipel] at (46.88,33.89) {${\sf Z}$};
\node[ipel] at (13.44,25.27) {${\sf L}^{*}$};
\node[ipel] at (55.23,23.78) {${\sf L}^{*}$};
\node[ipel] at (30.07,8.94) {${\sf S}$};
\draw[ipeheavier] (14.48,17.31)..controls(20.5,21.75)and(28.13,25)..(37.39,27.07);
\draw[ipeheavier] (55.16,17.09)..controls(51.04,20.47)and(45.61,23.46)..(38.88,26.05);
\pwdisks{1.8}{24.62/22.96,48.47/21.55}}
\pwdeffig{IA22cix}{%
\useasboundingbox (0,0) rectangle (152.4,44.4);
\path[fill=pwSeq] (20.68,14.3)..controls(17.34,13.63)and(16.16,9.3)..(19.27,6.29)..controls(22.38,3.29)and(29.77,1.61)..(37.1,2.28)..controls(44.44,2.95)and(51.71,5.96)..(54.01,9.46)..controls(56.32,12.97)and(53.65,16.97)..(49.65,16.97)..controls(45.65,16.97)and(40.32,12.97)..(34.91,12.47)..controls(29.5,11.97)and(24.01,14.97)..(20.68,14.3)--cycle;
\path[fill=pwSeq] (95.3,13.53)..controls(91.97,12.86)and(90.79,8.53)..(93.9,5.52)..controls(97,2.52)and(104.4,0.84)..(111.73,1.51)..controls(119.06,2.17)and(126.34,5.18)..(128.64,8.69)..controls(130.94,12.19)and(128.28,16.19)..(124.28,16.19)..controls(120.28,16.19)and(114.94,12.19)..(109.53,11.69)..controls(104.12,11.19)and(98.63,14.19)..(95.3,13.53)--cycle;
\path[fill=pwLock] (126.74,23.69)..controls(127.61,33.31)and(131.43,35.43)..(133.52,35.46)..controls(135.62,35.49)and(136,33.44)..(135.15,31.76)..controls(134.3,30.08)and(132.21,28.77)..(127,24.09);
\path[fill=pwDoor] (62.07,18.02)..controls(64.33,19.37)and(68.84,22.08)..(70.7,24.7)..controls(72.55,27.32)and(71.74,29.86)..(69.99,31.51)..controls(68.23,33.15)and(65.54,33.9)..(63.03,34.34)..controls(60.52,34.77)and(58.2,34.9)..(56.45,33.13)..controls(54.71,31.35)and(53.54,27.67)..(52.91,25.29)..controls(52.29,22.9)and(52.21,21.82)..(53.45,20.6)..controls(54.69,19.38)and(57.25,18.03)..(58.53,17.35)..controls(59.81,16.67)and(59.81,16.67)..(62.07,18.02)--cycle;
\path[fill=pwLock] (40.59,28.52)..controls(34.59,39.94)and(38.51,40.78)..(40.72,40.74)..controls(42.93,40.69)and(43.43,39.75)..(43.54,38.63)..controls(43.66,37.5)and(43.39,36.2)..(40.85,28.91);
\path[fill=pwDoor] (16.59,34.29)..controls(14.31,36.39)and(12.42,36.57)..(9.95,34.78)..controls(7.48,33)and(4.43,29.23)..(3.38,26.47)..controls(2.32,23.71)and(3.26,21.96)..(5.73,20.41)..controls(8.2,18.87)and(12.2,17.53)..(14.2,16.87)..controls(16.2,16.2)and(16.2,16.2)..(17.53,16.87)..controls(18.87,17.53)and(21.53,18.87)..(22.87,20.2)..controls(24.2,21.53)and(24.2,22.87)..(24.2,23.53)..controls(24.2,24.2)and(24.2,24.2)..(22.87,26.2)..controls(21.53,28.2)and(18.87,32.2)..(16.59,34.29)--cycle;
\draw[ipeheavier] (14.98,16.97)--(24.2,24.2)--(40.2,28.2)--(52.2,24.2)--(58.98,16.97);
\draw[ipeheavier] (14.98,16.97)..controls(18.98,0.97)and(58.98,8.97)..(58.98,16.97);
\node[pwpole] at (15.21,17.14) {};
\node[ipel] at (2.9,9.25) {$p_{1}$};
\node[pwpole] at (58.86,17.33) {};
\node[ipel] at (63.65,13.34) {$p_{2}$};
\pwdisks{1.8}{24.23/24.38,40.23/28.38,52.23/24.38}
\node[ipel] at (28.61,32.23) {${\sf H}$};
\node[ipel] at (8.24,24.64) {${\sf D}_{1}^*$};
\path[fill=pwLock] (115.22,27.74)..controls(109.22,39.16)and(113.13,40.01)..(115.34,39.97)..controls(117.55,39.92)and(118.05,38.98)..(118.17,37.85)..controls(118.28,36.73)and(118.01,35.42)..(115.48,28.14);
\path[fill=pwDoor] (91.21,33.52)..controls(88.94,35.61)and(87.05,35.8)..(84.58,34.01)..controls(82.11,32.22)and(79.06,28.46)..(78,25.7)..controls(76.95,22.94)and(77.89,21.18)..(80.36,19.64)..controls(82.83,18.09)and(86.83,16.76)..(88.83,16.09)..controls(90.83,15.43)and(90.83,15.43)..(92.16,16.09)..controls(93.49,16.76)and(96.16,18.09)..(97.49,19.43)..controls(98.83,20.76)and(98.83,22.09)..(98.83,22.76)..controls(98.83,23.43)and(98.83,23.43)..(97.49,25.43)..controls(96.16,27.43)and(93.49,31.43)..(91.21,33.52)--cycle;
\draw[ipeheavier] (89.61,16.19)--(98.83,23.43)--(114.83,27.43)--(126.83,23.43)--(133.61,16.19);
\draw[ipeheavier] (89.61,16.19)..controls(93.61,0.19)and(133.61,8.19)..(133.61,16.19);
\node[pwpole] at (89.83,16.37) {};
\node[ipel] at (77.53,8.47) {$p_{1}$};
\node[pwpole] at (133.48,16.55) {};
\node[ipel] at (138.28,12.57) {$p_{2}$};
\pwdisks{1.8}{98.85/23.61,114.85/27.61,126.85/23.61}
\node[ipel] at (103.24,31.46) {${\sf H}$};
\node[ipel] at (82.87,23.87) {${\sf D}_{1}^*$};
\node[ipel] at (56.4,23.85) {${\sf D}_{1}^*$};
\node[ipel] at (31.95,9.5) {${\sf S}$};
\node[ipel] at (106.64,9.11) {${\sf S}$};
\node[ipel] at (136.39,28.02) {${\sf H}_{1}$};}
\pwdeffig{IA22cixx}{%
\useasboundingbox (0,0) rectangle (176.4,44.4);
\path[fill=pwSeq] (20.68,14.3)..controls(17.34,13.63)and(16.16,9.3)..(19.27,6.29)..controls(22.38,3.29)and(29.77,1.61)..(37.1,2.28)..controls(44.44,2.95)and(51.71,5.96)..(54.01,9.46)..controls(56.32,12.97)and(53.65,16.97)..(49.65,16.97)..controls(45.65,16.97)and(40.32,12.97)..(34.91,12.47)..controls(29.5,11.97)and(24.01,14.97)..(20.68,14.3)--cycle;
\path[fill=pwDoorAny] (62.07,18.02)..controls(64.33,19.37)and(68.84,22.08)..(70.19,24.28)..controls(71.55,26.49)and(69.73,28.21)..(66.63,30.24)..controls(63.53,32.27)and(59.13,34.61)..(55.43,36.22)..controls(51.72,37.83)and(48.71,38.71)..(46.12,37.54)..controls(43.54,36.37)and(41.37,33.15)..(40.35,30.66)..controls(39.32,28.16)and(39.42,26.4)..(42.86,24.19)..controls(46.29,21.98)and(53.05,19.33)..(56.43,18)..controls(59.81,16.67)and(59.81,16.67)..(62.07,18.02)--cycle;
\path[fill=pwDoor] (9.24,32.09)..controls(6.54,29.01)and(5.37,24.6)..(6.79,21.74)..controls(8.2,18.87)and(12.2,17.53)..(14.2,16.87)..controls(16.2,16.2)and(16.2,16.2)..(17.97,17.16)..controls(19.73,18.12)and(23.26,20.03)..(23.96,23.78)..controls(24.65,27.52)and(22.51,33.09)..(19.33,35)..controls(16.15,36.91)and(11.93,35.16)..(9.24,32.09)--cycle;
\draw[ipeheavier] (14.98,16.97)--(24.2,24.2)--(40.2,28.2)--(52.2,24.2)--(58.98,16.97);
\draw[ipeheavier] (14.98,16.97)..controls(18.98,0.97)and(58.98,8.97)..(58.98,16.97);
\node[pwpole] at (15.21,17.14) {};
\node[ipel] at (2.9,9.25) {$p_{1}$};
\node[pwpole] at (58.86,17.33) {};
\node[ipel] at (63.65,13.34) {$p_{2}$};
\pwdisks{1.8}{24.23/24.38,40.23/28.38,52.23/24.38}
\node[ipel] at (54,26.47) {${\sf D}_{2}$};
\node[ipel] at (9.96,25.24) {${\sf D}_{1}^*$};
\node[ipel] at (31.02,9.95) {${\sf S}$};
\path[fill=pwSeq] (109.08,13.02)..controls(105.75,12.36)and(104.57,8.02)..(107.68,5.02)..controls(110.79,2.01)and(118.18,0.34)..(125.51,1)..controls(132.85,1.67)and(140.12,4.68)..(142.42,8.18)..controls(144.73,11.69)and(142.06,15.69)..(138.06,15.69)..controls(134.06,15.69)and(128.73,11.69)..(123.32,11.19)..controls(117.9,10.69)and(112.42,13.69)..(109.08,13.02)--cycle;
\path[fill=pwDoor] (150.48,16.75)..controls(152.73,18.1)and(157.25,20.8)..(159.25,23.6)..controls(161.24,26.4)and(160.72,29.3)..(157.62,31.33)..controls(154.51,33.36)and(148.83,34.51)..(144.48,35.53)..controls(140.13,36.55)and(137.12,37.43)..(134.53,36.26)..controls(131.94,35.09)and(129.78,31.87)..(128.75,29.38)..controls(127.73,26.89)and(127.83,25.12)..(131.27,22.91)..controls(134.7,20.7)and(141.46,18.05)..(144.84,16.72)..controls(148.22,15.4)and(148.22,15.4)..(150.48,16.75)--cycle;
\draw[ipeheavier] (103.39,15.69)--(112.61,22.92)--(128.61,26.92)--(140.61,22.92)--(147.39,15.69);
\draw[ipeheavier] (103.39,15.69)..controls(107.39,-0.31)and(147.39,7.69)..(147.39,15.69);
\node[ipel] at (91.31,7.97) {$p_{1}$};
\node[pwpole] at (147.27,16.05) {};
\node[ipel] at (152.06,12.07) {$p_{2}$};
\pwdisks{1.8}{128.63/27.1,140.63/23.1}
\node[ipel] at (142.41,25.19) {${\sf D}_2^*$};
\node[ipel] at (121.06,8.36) {${\sf S}$};
\node[ipel] at (97.76,26.06) {${\sf H}_{1}$};
\path[fill=pwLock] (112.25,24.15)..controls(106.25,35.57)and(110.16,36.42)..(112.37,36.37)..controls(114.58,36.32)and(115.08,35.38)..(115.2,34.26)..controls(115.31,33.14)and(115.04,31.83)..(112.51,24.54);
\pwdisks{1.8}{112.63/23.1}
\node[pwpole] at (103.61,15.86) {};}
\pwdeffig{IA22di}{%
\useasboundingbox (0,0) rectangle (153.78,44.4);
\path[fill=pwSeq] (20.68,14.3)..controls(17.34,13.63)and(16.16,9.3)..(19.27,6.29)..controls(22.38,3.29)and(29.77,1.61)..(37.1,2.28)..controls(44.44,2.95)and(51.71,5.96)..(54.01,9.46)..controls(56.32,12.97)and(53.65,16.97)..(49.65,16.97)..controls(45.65,16.97)and(40.32,12.97)..(34.91,12.47)..controls(29.5,11.97)and(24.01,14.97)..(20.68,14.3)--cycle;
\path[fill=pwSeq] (100.32,14.41)..controls(96.99,13.75)and(95.81,9.41)..(98.92,6.41)..controls(102.02,3.4)and(109.42,1.73)..(116.75,2.39)..controls(124.08,3.06)and(131.36,6.07)..(133.66,9.58)..controls(135.96,13.08)and(133.3,17.08)..(129.3,17.08)..controls(125.3,17.08)and(119.96,13.08)..(114.55,12.58)..controls(109.14,12.08)and(103.66,15.08)..(100.32,14.41)--cycle;
\path[fill=pwSeq] (26.07,29.32)..controls(25.56,27.62)and(26.34,26.03)..(27.66,25.1)..controls(28.98,24.17)and(30.82,23.91)..(32.79,24.11)..controls(34.75,24.31)and(36.84,24.96)..(38.77,25.21)..controls(40.71,25.46)and(42.49,25.3)..(44.37,25.57)..controls(46.25,25.85)and(48.22,26.55)..(49.4,27.95)..controls(50.59,29.35)and(50.98,31.44)..(49.65,32.81)..controls(48.32,34.17)and(45.27,34.81)..(43.26,34.93)..controls(41.25,35.06)and(40.28,34.67)..(38.28,34.53)..controls(36.28,34.39)and(33.25,34.5)..(30.83,33.66)..controls(28.4,32.81)and(26.59,31.02)..(26.07,29.32)--cycle;
\path[fill=pwDoor] (56.11,30.89)..controls(53.53,28.93)and(52.14,25.38)..(52.68,22.48)..controls(53.22,19.58)and(55.69,17.33)..(58.48,17.32)..controls(61.27,17.31)and(64.39,19.55)..(67.12,21.89)..controls(69.85,24.24)and(72.18,26.69)..(71.97,28.66)..controls(71.76,30.63)and(69.01,32.12)..(65.74,32.67)..controls(62.48,33.23)and(58.7,32.85)..(56.11,30.89)--cycle;
\path[fill=pwDoor] (5.49,31.11)..controls(2.79,28.03)and(1.62,23.63)..(3.04,20.76)..controls(4.45,17.89)and(8.45,16.56)..(10.45,15.89)..controls(12.45,15.22)and(12.45,15.22)..(14.22,16.18)..controls(15.98,17.14)and(19.51,19.05)..(20.21,22.8)..controls(20.9,26.54)and(18.76,32.11)..(15.58,34.02)..controls(12.4,35.94)and(8.18,34.18)..(5.49,31.11)--cycle;
\draw[ipeheavier] (14.98,16.97)..controls(18.98,0.97)and(58.98,8.97)..(58.98,16.97);
\node[ipel] at (2.9,9.25) {$p_{1}$};
\node[pwpole] at (58.86,17.33) {};
\node[ipel] at (63.65,13.34) {$p_{2}$};
\pwdisks{1.8}{19.92/25.24,30.24/29.28,43.76/30.18,53.1/25.5}
\node[ipel] at (4.98,23.84) {${\sf D}_{1}^*$};
\node[ipel] at (57.2,24.73) {${\sf D}_{1}^*$};
\node[ipel] at (32.99,33.73) {${\sf S}_{2}$};
\path[fill=pwSeq] (105.72,29.43)..controls(105.2,27.74)and(105.99,26.14)..(107.31,25.21)..controls(108.62,24.29)and(110.47,24.03)..(112.43,24.22)..controls(114.4,24.42)and(116.48,25.08)..(118.42,25.32)..controls(120.35,25.57)and(122.14,25.41)..(124.02,25.69)..controls(125.89,25.96)and(127.87,26.67)..(129.05,28.07)..controls(130.23,29.46)and(130.62,31.56)..(129.3,32.92)..controls(127.97,34.29)and(124.92,34.92)..(122.91,35.05)..controls(120.9,35.17)and(119.93,34.78)..(117.93,34.65)..controls(115.93,34.51)and(112.9,34.61)..(110.47,33.77)..controls(108.05,32.93)and(106.23,31.13)..(105.72,29.43)--cycle;
\path[fill=pwDoor] (85.13,31.22)..controls(82.44,28.14)and(81.27,23.74)..(82.68,20.87)..controls(84.1,18)and(88.1,16.67)..(90.1,16)..controls(92.1,15.34)and(92.1,15.34)..(93.86,16.29)..controls(95.63,17.25)and(99.16,19.17)..(99.85,22.91)..controls(100.55,26.66)and(98.41,32.23)..(95.23,34.14)..controls(92.05,36.05)and(87.83,34.3)..(85.13,31.22)--cycle;
\draw[ipeheavier] (94.63,17.08)..controls(98.63,1.08)and(138.63,9.08)..(138.63,17.08);
\node[pwpole] at (94.85,17.26) {};
\node[ipel] at (82.55,9.36) {$p_{1}$};
\node[pwpole] at (138.50,17.44) {};
\node[ipel] at (143.3,13.46) {$p_{2}$};
\pwdisks{1.8}{99.56/25.35,109.88/29.39,123.4/30.3}
\node[ipel] at (84.63,23.95) {${\sf D}_{1}^*$};
\node[ipel] at (112.63,33.84) {${\sf S}_{2}$};
\draw[ipeheavier] (15.07,17.15)--(20.11,25.51);
\node[pwpole] at (15.21,17.14) {};
\draw[ipeheavier] (20.15,25.05)--(30.42,29.06);
\draw[ipeheavier] (43.92,30.3)--(53.17,25.04);
\draw[ipeheavier] (53.22,25.14)--(57.45,18.88);
\draw[ipeheavier] (30.29,29.12)--(43.43,29.88);
\draw[ipeheavier] (96.07,18.83)--(99.67,25.43);
\draw[ipeheavier] (98.72,25.09)--(108.98,29.1);
\draw[ipeheavier] (108.88,29.49)--(122.02,30.25);
\draw[ipeheavier] (123.43,30.54)--(132.68,25.28);
\draw[ipeheavier] (133.03,24.85)--(137.26,18.59);
\node[ipel] at (31.43,9.74) {${\sf S}$};
\node[ipel] at (112.1,9.92) {${\sf S}$};
\path[fill=pwLock] (133.29,26.22)..controls(133.71,36.21)and(136.34,36.73)..(137.89,36.72)..controls(139.44,36.71)and(139.9,36.16)..(140.41,34.76)..controls(140.93,33.36)and(141.49,31.1)..(133.55,26.61);
\pwdisks{1.8}{132.75/25.61}
\node[ipel] at (138.76,24.01) {${\sf H}_{1}$};}
\pwdeffig{IA22dii}{%
\useasboundingbox (0,0) rectangle (153.22,44.63);
\path[fill=pwDoor] (5.49,31.11)..controls(2.79,28.03)and(1.62,23.63)..(3.04,20.76)..controls(4.45,17.89)and(8.45,16.56)..(10.45,15.89)..controls(12.45,15.22)and(12.45,15.22)..(14.22,16.18)..controls(15.98,17.14)and(19.51,19.05)..(20.21,22.8)..controls(20.9,26.54)and(18.76,32.11)..(15.58,34.02)..controls(12.4,35.94)and(8.18,34.18)..(5.49,31.11)--cycle;
\node[ipel] at (4.98,23.84) {${\sf D}_{1}^*$};
\path[fill=pwSeq] (20.68,14.3)..controls(17.34,13.63)and(16.16,9.3)..(19.27,6.29)..controls(22.38,3.29)and(29.77,1.61)..(37.1,2.28)..controls(44.44,2.95)and(51.71,5.96)..(54.01,9.46)..controls(56.32,12.97)and(53.65,16.97)..(49.65,16.97)..controls(45.65,16.97)and(40.32,12.97)..(34.91,12.47)..controls(29.5,11.97)and(24.01,14.97)..(20.68,14.3)--cycle;
\path[fill=pwSeq] (100.46,14.78)..controls(97.13,14.11)and(95.95,9.78)..(99.06,6.78)..controls(102.16,3.77)and(109.56,2.09)..(116.89,2.76)..controls(124.22,3.43)and(131.5,6.44)..(133.8,9.94)..controls(136.1,13.45)and(133.44,17.45)..(129.44,17.45)..controls(125.44,17.45)and(120.1,13.45)..(114.69,12.95)..controls(109.28,12.45)and(103.79,15.45)..(100.46,14.78)--cycle;
\path[fill=pwSeq] (24.63,30.17)..controls(23.67,28.36)and(24.64,25.67)..(26.04,24.58)..controls(27.45,23.49)and(29.28,23.98)..(31.55,24.66)..controls(33.83,25.34)and(36.54,26.2)..(37.64,27.91)..controls(38.75,29.62)and(38.25,32.19)..(36.94,33.32)..controls(35.63,34.46)and(33.5,34.18)..(30.99,33.56)..controls(28.48,32.94)and(25.59,31.99)..(24.63,30.17)--cycle;
\path[fill=pwDoorAny] (48.41,36.3)..controls(45.03,34.23)and(42.91,30.59)..(44.74,26.8)..controls(46.58,23)and(52.37,19.04)..(56.82,18.17)..controls(61.27,17.31)and(64.39,19.55)..(66.45,22.14)..controls(68.52,24.74)and(69.52,27.68)..(68.45,30.62)..controls(67.37,33.55)and(64.22,36.47)..(60.32,37.68)..controls(56.42,38.88)and(51.79,38.37)..(48.41,36.3)--cycle;
\draw[ipeheavier] (14.98,16.97)..controls(18.98,0.97)and(58.98,8.97)..(58.98,16.97);
\node[pwpole] at (15.21,17.14) {};
\node[ipel] at (2.9,9.25) {$p_{1}$};
\node[pwpole] at (58.86,17.33) {};
\node[ipel] at (63.65,13.34) {$p_{2}$};
\pwdisks{1.8}{19.92/25.24,30.24/29.28,43.76/30.18,53.1/25.5}
\node[ipel] at (22.49,35.46) {${\sf S}_{1}$};
\node[ipel] at (53.1,29.33) {${\sf D}_{2}$};
\path[fill=pwSeq] (103.72,30.67)..controls(102.76,28.86)and(103.73,26.17)..(105.13,25.08)..controls(106.54,23.99)and(108.37,24.48)..(110.64,25.16)..controls(112.92,25.84)and(115.63,26.7)..(116.73,28.42)..controls(117.84,30.13)and(117.34,32.69)..(116.03,33.82)..controls(114.72,34.96)and(112.59,34.68)..(110.08,34.06)..controls(107.57,33.44)and(104.68,32.49)..(103.72,30.67)--cycle;
\path[fill=pwDoor] (127.5,36.8)..controls(124.12,34.73)and(122,31.1)..(123.83,27.3)..controls(125.67,23.5)and(131.46,19.54)..(135.91,18.67)..controls(140.36,17.81)and(143.48,20.05)..(145.54,22.64)..controls(147.61,25.24)and(148.61,28.18)..(147.54,31.12)..controls(146.46,34.05)and(143.31,36.97)..(139.41,38.18)..controls(135.51,39.38)and(130.88,38.87)..(127.5,36.8)--cycle;
\draw[ipeheavier] (94.07,17.47)..controls(98.07,1.47)and(138.07,9.47)..(138.07,17.47);
\node[ipel] at (81.99,9.75) {$p_{1}$};
\node[pwpole] at (137.95,17.83) {};
\node[ipel] at (142.74,13.84) {$p_{2}$};
\pwdisks{1.8}{109.33/29.78,122.85/30.68,132.19/26}
\node[ipel] at (132.19,29.83) {${\sf D}_{2}^*$};
\node[ipel] at (105.08,36.71) {${\sf S}_{1}$};
\node[ipel] at (32.39,9.69) {${\sf S}$};
\node[ipel] at (112.19,9.59) {${\sf S}$};
\draw[ipeheavier] (15.99,19.05)--(19.79,24.85);
\draw[ipeheavier] (58.06,19.36)--(53.23,25.25);
\draw[ipeheavier] (53.23,25.25)--(43.94,30.01);
\draw[ipeheavier] (20.18,24.98)--(30.56,29.1);
\draw[ipeheavier] (30.56,29.1)--(43.76,30.07);
\draw[ipeheavier] (137.01,20.13)--(132.18,26.01);
\draw[ipeheavier] (132.18,26.01)--(122.89,30.78);
\draw[ipeheavier] (99.13,25.75)--(109.51,29.87);
\draw[ipeheavier] (109.51,29.87)--(122.71,30.83);
\node[ipel] at (83.09,24.01) {${\sf H}_{1}$};
\path[fill=pwLock] (99.1,24.76)..controls(90.41,32.62)and(92.36,35.55)..(93.77,36.55)..controls(95.18,37.54)and(96.03,36.61)..(96.97,35.28)..controls(97.91,33.96)and(98.92,32.26)..(98.61,25.37);
\pwdisks{1.8}{99.01/25.74}
\node[pwpole] at (94.30,17.64) {};
\draw[ipeheavier] (94.94,19.81)--(98.74,25.61);}
\pwdeffig{IA22diii}{%
\useasboundingbox (0,0) rectangle (152.4,44.4);
\path[fill=pwDoorTrivial] (118.32,42.06)..controls(115.16,40.64)and(117.15,37.68)..(117.95,34.98)..controls(118.75,32.29)and(118.36,29.87)..(121.06,26.67)..controls(123.77,23.48)and(129.56,19.51)..(134.01,18.65)..controls(138.46,17.79)and(141.58,20.03)..(143.64,22.62)..controls(145.7,25.21)and(146.71,28.16)..(145.61,31.65)..controls(144.5,35.14)and(141.3,39.18)..(135.54,41.26)..controls(129.78,43.35)and(121.48,43.47)..(118.32,42.06)--cycle;
\path[fill=pwLock] (121.23,30.33)..controls(120.2,35.04)and(120.8,37.87)..(122.29,39.56)..controls(123.78,41.24)and(126.17,41.77)..(126.61,40.51)..controls(127.04,39.25)and(125.54,36.2)..(120.74,30.95);
\path[fill=pwSeq] (20.68,14.3)..controls(17.34,13.63)and(16.16,9.3)..(19.27,6.29)..controls(22.38,3.29)and(29.77,1.61)..(37.1,2.28)..controls(44.44,2.95)and(51.71,5.96)..(54.01,9.46)..controls(56.32,12.97)and(53.65,16.97)..(49.65,16.97)..controls(45.65,16.97)and(40.32,12.97)..(34.91,12.47)..controls(29.5,11.97)and(24.01,14.97)..(20.68,14.3)--cycle;
\path[fill=pwSeq] (98.16,15.25)..controls(94.82,14.58)and(93.64,10.25)..(96.75,7.24)..controls(99.86,4.24)and(107.25,2.56)..(114.58,3.23)..controls(121.92,3.89)and(129.19,6.9)..(131.49,10.41)..controls(133.8,13.91)and(131.13,17.91)..(127.13,17.91)..controls(123.13,17.91)and(117.8,13.91)..(112.39,13.41)..controls(106.98,12.91)and(101.49,15.91)..(98.16,15.25)--cycle;
\path[fill=pwDoor] (6.98,32.26)..controls(4.29,29.18)and(3.12,24.78)..(4.53,21.91)..controls(5.95,19.04)and(9.95,17.71)..(11.95,17.04)..controls(13.95,16.38)and(13.95,16.38)..(17.14,18.21)..controls(20.32,20.05)and(26.7,23.72)..(27.4,27.47)..controls(28.09,31.21)and(23.11,35.02)..(18.5,36.06)..controls(13.9,37.09)and(9.68,35.34)..(6.98,32.26)--cycle;
\path[fill=pwDoor] (48.41,36.3)..controls(45.03,34.23)and(42.91,30.59)..(44.74,26.8)..controls(46.58,23)and(52.37,19.04)..(56.82,18.17)..controls(61.27,17.31)and(64.39,19.55)..(66.45,22.14)..controls(68.52,24.74)and(69.52,27.68)..(68.45,30.62)..controls(67.37,33.55)and(64.22,36.47)..(60.32,37.68)..controls(56.42,38.88)and(51.79,38.37)..(48.41,36.3)--cycle;
\draw[ipeheavier] (14.98,16.97)..controls(18.98,0.97)and(58.98,8.97)..(58.98,16.97);
\node[pwpole] at (15.21,17.14) {};
\node[ipel] at (2.9,9.25) {$p_{1}$};
\node[pwpole] at (58.86,17.33) {};
\node[ipel] at (63.65,13.34) {$p_{2}$};
\pwdisks{1.8}{19.92/25.24,43.76/30.18,53.1/25.5}
\node[ipel] at (4.98,23.84) {${\sf D}_{2}^*$};
\pwdisks{1.8}{27.44/28.2}
\path[fill=pwSeq] (32.64,26.38)..controls(34.72,25.49)and(38.07,26.38)..(39.5,28.11)..controls(40.92,29.83)and(40.43,32.39)..(38.35,33.29)..controls(36.27,34.18)and(32.62,33.41)..(31.19,31.68)..controls(29.76,29.96)and(30.56,27.28)..(32.64,26.38)--cycle;
\node[ipel] at (55.03,27.39) {${\sf D}_{2}^*$};
\path[fill=pwDoor] (84.46,33.21)..controls(81.77,30.13)and(80.6,25.73)..(82.01,22.86)..controls(83.43,19.99)and(87.43,18.65)..(89.43,17.99)..controls(91.43,17.32)and(91.43,17.32)..(94.62,19.16)..controls(97.8,21)and(104.18,24.67)..(104.88,28.41)..controls(105.57,32.16)and(100.59,35.97)..(95.98,37)..controls(91.38,38.03)and(87.16,36.28)..(84.46,33.21)--cycle;
\draw[ipeheavier] (92.46,17.91)..controls(96.46,1.91)and(136.46,9.91)..(136.46,17.91);
\node[pwpole] at (92.68,18.09) {};
\node[ipel] at (80.38,10.19) {$p_{1}$};
\node[ipel] at (141.13,14.29) {$p_{2}$};
\pwdisks{1.8}{97.4/26.18}
\node[ipel] at (82.46,24.78) {${\sf D}_{2}^*$};
\pwdisks{1.8}{104.92/29.15}
\path[fill=pwSeq] (110.12,27.33)..controls(112.2,26.44)and(115.55,27.33)..(116.98,29.05)..controls(118.4,30.78)and(117.91,33.34)..(115.83,34.23)..controls(113.75,35.13)and(110.1,34.36)..(108.67,32.63)..controls(107.24,30.9)and(108.04,28.22)..(110.12,27.33)--cycle;
\draw[ipeheavier] (16.14,19.21)--(19.82,24.94);
\draw[ipeheavier] (19.72,24.97)--(27.34,28.07);
\draw[ipeheavier] (43.62,30.18)--(53.23,25.47);
\draw[ipeheavier] (53.23,25.47)--(57.52,19.31);
\draw[ipeheavier] (27.23,28.09)--(35.3,29.18);
\draw[ipeheavier] (35.3,29.18)--(43.83,30.17);
\draw[ipeheavier] (93.86,20.22)--(97.54,25.95);
\draw[ipeheavier] (97.43,25.98)--(105.06,29.08);
\draw[ipeheavier] (104.95,29.1)--(113.01,30.19);
\draw[ipeheavier] (113.01,30.19)--(121.54,31.18);
\node[ipel] at (32.15,11.11) {${\sf S}$};
\node[ipel] at (110.24,11.1) {${\sf S}$};
\node[ipel] at (31.46,34.2) {${\sf S}$};
\node[ipel] at (107.33,34.92) {${\sf S}$};
\node[pwpole] at (136.34,18.27) {};
\pwdisks{1.8}{121.24/31.13,130.58/26.44}
\draw[ipeheavier] (121.33,31.19)--(130.95,26.49);
\draw[ipeheavier] (130.95,26.49)--(135.24,20.33);
\node[ipel] at (138.14,25.34) {$x$};
\node[ipel] at (129.54,34.02) {${\sf H}$};}
\pwdeffig{IA31}{%
\useasboundingbox (0,0) rectangle (112.4,64.4);
\path[fill=pwSeq] (81.91,18.95)..controls(83.17,18.57)and(84.27,16.87)..(84.28,15.61)..controls(84.29,14.35)and(83.21,13.53)..(82.32,12.83)..controls(81.43,12.13)and(80.73,11.55)..(79.74,12.06)..controls(78.76,12.57)and(77.47,14.17)..(77.11,15.24)..controls(76.74,16.32)and(77.29,16.87)..(78.27,17.62)..controls(79.25,18.37)and(80.66,19.32)..(81.91,18.95)--cycle;
\path[fill=pwLock] (59.55,50.11)..controls(53.55,61.53)and(57.47,62.38)..(59.68,62.33)..controls(61.89,62.28)and(62.39,61.34)..(62.51,60.22)..controls(62.62,59.1)and(62.35,57.79)..(59.81,50.5);
\path[fill=pwLock] (56.88,13.23)..controls(63.32,2.04)and(59.44,1.05)..(57.23,1.01)..controls(55.02,0.97)and(54.48,1.89)..(54.32,3.01)..controls(54.17,4.13)and(54.39,5.45)..(56.64,12.82);
\path[fill=pwDoorAny] (104.51,19.92)..controls(106.41,17.15)and(105.27,12.99)..(102.49,11.22)..controls(99.71,9.44)and(95.3,10.05)..(92.02,11.81)..controls(88.74,13.57)and(86.59,16.48)..(86.01,18.6)..controls(85.44,20.73)and(86.44,22.07)..(87.82,23.08)..controls(89.2,24.09)and(90.96,24.76)..(91.84,25.09)..controls(92.72,25.43)and(92.72,25.43)..(95.19,24.74)..controls(97.66,24.06)and(102.6,22.68)..(104.51,19.92)--cycle;
\path[fill=pwPencilFill] (90.64,25.84)..controls(88.5,25.66)and(84.29,25.15)..(81.5,23.59)..controls(78.71,22.04)and(77.34,19.43)..(76.61,17.46)..controls(75.89,15.5)and(75.81,14.17)..(73.25,13.18)..controls(70.69,12.19)and(65.64,11.54)..(62.33,11.47)..controls(59.03,11.39)and(57.46,11.89)..(56.65,12.55)..controls(55.85,13.2)and(55.81,14.02)..(57.48,16.74)..controls(59.16,19.46)and(62.56,24.07)..(67.46,26.55)..controls(72.35,29.03)and(78.74,29.38)..(83.23,28.88)..controls(87.71,28.39)and(90.29,27.06)..(91.56,26.47)..controls(92.82,25.88)and(92.77,26.02)..(90.64,25.84)--cycle;
\path[fill=pwSeq] (46.04,18.33)..controls(42.69,18.99)and(37.67,20.05)..(35.16,20.57)..controls(32.65,21.1)and(32.65,21.1)..(31.32,19.77)..controls(29.98,18.44)and(27.32,15.77)..(28.91,13.82)..controls(30.49,11.87)and(36.33,10.64)..(40.71,9.8)..controls(45.08,8.97)and(47.99,8.53)..(49.75,9.82)..controls(51.52,11.1)and(52.14,14.12)..(51.61,15.75)..controls(51.08,17.39)and(49.4,17.66)..(46.04,18.33)--cycle;
\path[fill=pwSeq] (81.56,46.48)..controls(85.86,44.17)and(88.81,41.61)..(90.9,39.15)..controls(92.99,36.68)and(94.22,34.3)..(93.66,32.82)..controls(93.09,31.35)and(90.75,30.77)..(87.7,32.09)..controls(84.65,33.41)and(80.9,36.61)..(76.88,39.32)..controls(72.86,42.04)and(68.56,44.25)..(66.7,46.44)..controls(64.84,48.63)and(65.41,50.79)..(68.51,50.83)..controls(71.62,50.87)and(77.26,48.8)..(81.56,46.48)--cycle;
\path[fill=pwSeq] (34.17,45.84)..controls(35.52,45.47)and(36.83,43.77)..(36.83,42.51)..controls(36.84,41.25)and(35.56,40.43)..(34.28,39.38)..controls(32.99,38.34)and(31.71,37.07)..(30.44,37.31)..controls(29.17,37.55)and(27.92,39.28)..(27.85,40.7)..controls(27.78,42.12)and(28.88,43.21)..(30.14,44.24)..controls(31.4,45.26)and(32.81,46.21)..(34.17,45.84)--cycle;
\path[fill=pwPencilFill] (31.98,29.77)..controls(33.98,31.77)and(35.32,34.44)..(36.65,37.1)..controls(37.98,39.77)and(39.32,42.44)..(39.98,44.44)..controls(40.65,46.44)and(40.65,47.77)..(43.15,48.92)..controls(45.65,50.07)and(50.65,51.03)..(53.94,51.32)..controls(57.24,51.6)and(58.83,51.2)..(59.67,50.6)..controls(60.52,49.99)and(60.61,49.18)..(59.13,46.16)..controls(57.65,43.15)and(54.59,37.93)..(49.25,34.05)..controls(43.91,30.17)and(36.28,27.64)..(31.8,26.37)..controls(27.32,25.1)and(25.98,25.1)..(26.65,25.77)..controls(27.32,26.44)and(29.98,27.77)..(31.98,29.77)--cycle;
\draw[ipeheavier] (24.65,25.1)..controls(28.65,9.1)and(88.65,9.1)..(92.65,25.1);
\path[fill=pwDoorAny] (11.32,31.1)..controls(8.65,34.44)and(8.65,39.77)..(11.52,41.61)..controls(14.38,43.45)and(20.11,41.79)..(23.63,39.94)..controls(27.14,38.09)and(28.44,36.05)..(28.91,34.21)..controls(29.37,32.37)and(29.01,30.74)..(28.17,29.25)..controls(27.32,27.77)and(25.98,26.44)..(25.32,25.77)..controls(24.65,25.1)and(24.65,25.1)..(21.98,25.77)..controls(19.32,26.44)and(13.98,27.77)..(11.32,31.1)--cycle;
\draw[ipeheavier] (24.57,25.38)..controls(24.65,57.1)and(92.65,57.1)..(92.65,25.1);
\node[pwpole] at (24.87,25.28) {};
\node[pwpole] at (92.53,25.46) {};
\node[ipel] at (12.57,17.38) {$p_{1}$};
\node[ipel] at (14.88,32.14) {${\sf D}$};
\pwdisks{1.8}{40.45/45.54,26.96/34.95}
\node[ipel] at (86.95,44.14) {${\sf S}$};
\node[ipel] at (24.12,45.22) {${\sf S}$};
\pwdisks{1.8}{59.99/49.24,72.85/14.34,57.41/13.03}
\node[ipel] at (39.35,17.24) {${\sf S}$};
\pwdisks{1.8}{86.21/18.29}
\node[ipel] at (95.69,29.53) {$p_{2}$};
\node[ipel] at (92.83,14.16) {${\sf D}$};
\node[ipel] at (62.18,2.25) {${\sf H}$};
\node[ipel] at (64.19,54.29) {${\sf H}$};
\node[ipel] at (44.41,37.38) {${\sf P}$};
\node[ipel] at (66.27,17.92) {${\sf P}$};
\node[ipel] at (80.7,4) {${\sf S}$};}
\pwdeffig{IA32}{%
\useasboundingbox (0,0) rectangle (112.4,64.4);
\path[fill=pwLock] (59.55,50.11)..controls(53.55,61.53)and(57.47,62.38)..(59.68,62.33)..controls(61.89,62.28)and(62.39,61.34)..(62.51,60.22)..controls(62.62,59.1)and(62.35,57.79)..(59.81,50.5);
\path[fill=pwDoor] (104.51,19.92)..controls(106.41,17.15)and(105.27,12.99)..(102.49,11.22)..controls(99.71,9.44)and(95.3,10.05)..(92.02,11.81)..controls(88.74,13.57)and(86.59,16.48)..(86.01,18.6)..controls(85.44,20.73)and(86.44,22.07)..(87.82,23.08)..controls(89.2,24.09)and(90.96,24.76)..(91.84,25.09)..controls(92.72,25.43)and(92.72,25.43)..(95.19,24.74)..controls(97.66,24.06)and(102.6,22.68)..(104.51,19.92)--cycle;
\path[fill=pwSeq] (71.7,18.12)..controls(67.94,17.71)and(62.45,17.36)..(55.65,17.86)..controls(48.85,18.37)and(40.75,19.73)..(36.7,20.42)..controls(32.65,21.1)and(32.65,21.1)..(31.32,19.77)..controls(29.98,18.44)and(27.32,15.77)..(31.78,13.72)..controls(36.25,11.67)and(47.84,10.23)..(58.22,10.03)..controls(68.59,9.82)and(77.75,10.84)..(81.09,12.61)..controls(84.43,14.38)and(81.95,16.89)..(79.71,17.93)..controls(77.46,18.96)and(75.45,18.52)..(71.7,18.12)--cycle;
\path[fill=pwSeq] (83.16,45.63)..controls(87.76,42.54)and(90.79,38.75)..(92.44,36.44)..controls(94.1,34.13)and(94.38,33.29)..(93.7,32.12)..controls(93.01,30.95)and(91.36,29.45)..(89.31,30.53)..controls(87.27,31.6)and(84.83,35.25)..(81.1,38.02)..controls(77.36,40.79)and(72.32,42.68)..(69.21,43.87)..controls(66.1,45.07)and(64.91,45.56)..(64.73,47.06)..controls(64.55,48.55)and(65.39,51.04)..(68.9,51.09)..controls(72.4,51.13)and(78.56,48.73)..(83.16,45.63)--cycle;
\path[fill=pwSeq] (34.17,45.84)..controls(35.52,45.47)and(36.83,43.77)..(36.83,42.51)..controls(36.84,41.25)and(35.56,40.43)..(34.28,39.38)..controls(32.99,38.34)and(31.71,37.07)..(30.44,37.31)..controls(29.17,37.55)and(27.92,39.28)..(27.85,40.7)..controls(27.78,42.12)and(28.88,43.21)..(30.14,44.24)..controls(31.4,45.26)and(32.81,46.21)..(34.17,45.84)--cycle;
\path[fill=pwPencilFill] (31.98,29.77)..controls(33.98,31.77)and(35.32,34.44)..(36.65,37.1)..controls(37.98,39.77)and(39.32,42.44)..(39.98,44.44)..controls(40.65,46.44)and(40.65,47.77)..(43.15,48.92)..controls(45.65,50.07)and(50.65,51.03)..(53.94,51.32)..controls(57.24,51.6)and(58.83,51.2)..(59.67,50.6)..controls(60.52,49.99)and(60.61,49.18)..(58.65,46.89)..controls(56.68,44.61)and(52.67,40.86)..(47.33,36.98)..controls(41.98,33.1)and(35.32,29.1)..(31.32,27.1)..controls(27.32,25.1)and(25.98,25.1)..(26.65,25.77)..controls(27.32,26.44)and(29.98,27.77)..(31.98,29.77)--cycle;
\draw[ipeheavier] (24.65,25.1)..controls(28.65,9.1)and(88.65,9.1)..(92.65,25.1);
\path[fill=pwDoorAny] (11.32,31.1)..controls(8.65,34.44)and(8.65,39.77)..(11.52,41.61)..controls(14.38,43.45)and(20.11,41.79)..(23.63,39.94)..controls(27.14,38.09)and(28.44,36.05)..(28.91,34.21)..controls(29.37,32.37)and(29.01,30.74)..(28.17,29.25)..controls(27.32,27.77)and(25.98,26.44)..(25.32,25.77)..controls(24.65,25.1)and(24.65,25.1)..(21.98,25.77)..controls(19.32,26.44)and(13.98,27.77)..(11.32,31.1)--cycle;
\draw[ipeheavier] (24.57,25.38)..controls(24.65,57.1)and(92.65,57.1)..(92.65,25.1);
\node[pwpole] at (24.87,25.28) {};
\node[pwpole] at (92.53,25.46) {};
\node[ipel] at (12.57,17.38) {$p_{1}$};
\node[ipel] at (14.88,32.14) {${\sf D}$};
\pwdisks{1.8}{40.45/45.54,26.96/34.95}
\node[ipel] at (86.95,44.14) {${\sf S}$};
\node[ipel] at (24.12,45.22) {${\sf S}$};
\pwdisks{1.8}{59.99/49.24}
\node[ipel] at (46.42,52) {${\sf P}$};
\pwdisks{1.8}{86.21/18.29}
\node[ipel] at (95.69,29.53) {$p_{2}$};
\node[ipel] at (92.83,14.16) {${\sf D}^*$};
\node[ipel] at (64.19,54.29) {${\sf H}$};
\node[ipel] at (54.65,16.11) {${\sf S}$};}
\pwdeffig{IA33}{%
\useasboundingbox (0,0) rectangle (112.4,64.4);
\path[fill=pwDoor] (104.51,19.92)..controls(106.41,17.15)and(105.27,12.99)..(102.49,11.22)..controls(99.71,9.44)and(95.3,10.05)..(92.02,11.81)..controls(88.74,13.57)and(86.59,16.48)..(86.01,18.6)..controls(85.44,20.73)and(86.44,22.07)..(87.82,23.08)..controls(89.2,24.09)and(90.96,24.76)..(91.84,25.09)..controls(92.72,25.43)and(92.72,25.43)..(95.19,24.74)..controls(97.66,24.06)and(102.6,22.68)..(104.51,19.92)--cycle;
\path[fill=pwSeq] (71.7,18.12)..controls(67.94,17.71)and(62.45,17.36)..(55.65,17.86)..controls(48.85,18.37)and(40.75,19.73)..(36.7,20.42)..controls(32.65,21.1)and(32.65,21.1)..(31.32,19.77)..controls(29.98,18.44)and(27.32,15.77)..(31.78,13.72)..controls(36.25,11.67)and(47.84,10.23)..(58.22,10.03)..controls(68.59,9.82)and(77.75,10.84)..(81.09,12.61)..controls(84.43,14.38)and(81.95,16.89)..(79.71,17.93)..controls(77.46,18.96)and(75.45,18.52)..(71.7,18.12)--cycle;
\path[fill=pwSeq] (33.22,48.16)..controls(38.96,50.99)and(51.64,53.77)..(61.53,53.43)..controls(71.41,53.1)and(78.49,49.64)..(83.57,46.27)..controls(88.65,42.9)and(91.71,39.61)..(93.19,37.29)..controls(94.66,34.96)and(94.55,33.6)..(93.59,32.21)..controls(92.63,30.82)and(90.84,29.4)..(88.64,30.51)..controls(86.45,31.62)and(83.85,35.25)..(79.01,38.69)..controls(74.17,42.13)and(67.08,45.38)..(58.98,45.09)..controls(50.88,44.79)and(41.77,40.95)..(36.75,39.43)..controls(31.73,37.92)and(30.8,38.73)..(29.74,40.59)..controls(28.68,42.44)and(27.48,45.33)..(33.22,48.16)--cycle;
\draw[ipeheavier] (24.65,25.1)..controls(28.65,9.1)and(88.65,9.1)..(92.65,25.1);
\path[fill=pwDoor] (11.32,31.1)..controls(8.65,34.44)and(8.65,39.77)..(11.52,41.61)..controls(14.38,43.45)and(20.11,41.79)..(23.63,39.94)..controls(27.14,38.09)and(28.44,36.05)..(28.91,34.21)..controls(29.37,32.37)and(29.01,30.74)..(28.17,29.25)..controls(27.32,27.77)and(25.98,26.44)..(25.32,25.77)..controls(24.65,25.1)and(24.65,25.1)..(21.98,25.77)..controls(19.32,26.44)and(13.98,27.77)..(11.32,31.1)--cycle;
\draw[ipeheavier] (24.57,25.38)..controls(24.65,57.1)and(92.65,57.1)..(92.65,25.1);
\node[pwpole] at (24.87,25.28) {};
\node[pwpole] at (92.53,25.46) {};
\node[ipel] at (12.57,17.38) {$p_{1}$};
\pwdisks{1.8}{26.96/34.95,86.21/18.29}
\node[ipel] at (95.69,29.53) {$p_{2}$};
\node[ipel] at (92.83,14.16) {${\sf D}^*$};
\node[ipel] at (54.65,16.11) {${\sf S}$};
\node[ipel] at (54.93,39.7) {${\sf S}$};
\node[ipel] at (11.48,32.27) {${\sf D}^*$};}
\pwdeffig{IB11}{%
\useasboundingbox (0,0) rectangle (112.85,49.3);
\path[fill=pwZone] (42.26,37.46)..controls(43.81,36.16)and(46.9,33.56)..(48.13,30.61)..controls(49.36,27.67)and(48.72,24.38)..(47.52,21.58)..controls(46.31,18.79)and(44.53,16.48)..(43.64,15.33)..controls(42.76,14.18)and(42.76,14.18)..(43.08,13.27)..controls(43.41,12.36)and(44.06,10.54)..(47.79,10.04)..controls(51.52,9.53)and(58.32,10.33)..(63.11,10.73)..controls(67.9,11.12)and(70.67,11.11)..(72.25,11.43)..controls(73.83,11.76)and(74.22,12.42)..(74.67,14.78)..controls(75.12,17.13)and(75.62,21.18)..(75.87,24.88)..controls(76.11,28.59)and(76.08,31.96)..(75.74,34.42)..controls(75.39,36.88)and(74.72,38.42)..(74.36,39.32)..controls(73.99,40.22)and(73.93,40.47)..(73.95,40.91)..controls(73.96,41.35)and(74.05,41.99)..(71.44,42.64)..controls(68.83,43.3)and(63.53,43.97)..(58.3,44.13)..controls(53.07,44.29)and(47.91,43.94)..(44.99,42.95)..controls(42.07,41.96)and(41.39,40.34)..(41.06,39.53)..controls(40.72,38.73)and(40.72,38.75)..(42.26,37.46)--cycle;
\path[fill=pwSeq] (35.02,21.77)..controls(36.78,21.05)and(37.48,20.6)..(38.58,20.01)..controls(39.68,19.42)and(41.19,18.7)..(41.63,16.89)..controls(42.07,15.08)and(41.45,12.19)..(38.45,11.87)..controls(35.45,11.55)and(30.06,13.8)..(27.86,16.33)..controls(25.66,18.86)and(26.65,21.67)..(28.55,22.58)..controls(30.45,23.49)and(33.27,22.5)..(35.02,21.77)--cycle;
\path[fill=pwSeq] (32.09,39.19)..controls(34.91,41.14)and(37.39,41.51)..(39.01,40.79)..controls(40.64,40.07)and(41.41,38.27)..(39.92,35.65)..controls(38.44,33.03)and(34.68,29.6)..(31.48,28.55)..controls(28.27,27.5)and(25.6,28.84)..(25.85,31.27)..controls(26.1,33.7)and(29.27,37.24)..(32.09,39.19)--cycle;
\path[fill=pwCrossFill] (42.53,15.46)..controls(42.36,16.94)and(42.09,20.13)..(41.99,23.01)..controls(41.88,25.88)and(41.95,28.43)..(41.73,31.11)..controls(41.52,33.79)and(41.01,36.61)..(40.77,37.99)..controls(40.52,39.37)and(40.54,39.31)..(40.53,39.24)..controls(40.52,39.17)and(40.48,39.09)..(41.44,37.63)..controls(42.4,36.18)and(44.36,33.35)..(45.4,30.88)..controls(46.44,28.41)and(46.56,26.29)..(45.98,23.61)..controls(45.4,20.92)and(44.12,17.68)..(43.44,15.94)..controls(42.77,14.21)and(42.7,13.98)..(42.53,15.46)--cycle;
\path[fill=pwSeq] (82.06,20.3)..controls(84.33,21.31)and(87.01,22.72)..(89.12,22.34)..controls(91.23,21.96)and(92.76,19.8)..(91.52,17.52)..controls(90.28,15.23)and(86.26,12.83)..(83.23,12.9)..controls(80.19,12.97)and(78.15,15.52)..(78.05,17.1)..controls(77.95,18.68)and(79.8,19.29)..(82.06,20.3)--cycle;
\path[fill=pwSeq] (84.28,38.96)..controls(87.01,37.38)and(90.93,34.24)..(91.66,31.86)..controls(92.39,29.48)and(89.93,27.86)..(87.09,28.5)..controls(84.25,29.13)and(81.04,32.02)..(79.54,34.42)..controls(78.04,36.81)and(78.26,38.71)..(79.13,39.64)..controls(80.01,40.57)and(81.54,40.54)..(84.28,38.96)--cycle;
\draw[ipeheavier] (24.65,25.1)..controls(28.65,9.1)and(88.65,9.1)..(92.65,25.1);
\draw[ipeheavier] (24.57,25.38)..controls(36.65,49.1)and(84.65,45.1)..(92.65,25.1);
\node[pwpole] at (24.87,25.28) {};
\node[pwpole] at (92.53,25.46) {};
\node[ipel] at (12.57,17.38) {$p_{1}$};
\node[ipel] at (95.69,29.53) {$p_{2}$};
\pwdisks{1.8}{40.49/38.92,42.55/14.35,73.99/14.23,74.46/39.33}
\node[ipel] at (23.91,37.5) {${\sf S}_1$};
\node[ipel] at (25.02,9.74) {${\sf S}_1$};
\node[ipel] at (56.27,24.3) {${\sf F}$};
\node[ipel] at (83.72,38.76) {${\sf S}$};
\node[ipel] at (86.63,10.48) {${\sf S}$};
\node[ipel] at (36.01,23.57) {${\sf L}$};}
\pwdeffig{IB12a}{%
\useasboundingbox (0,0) rectangle (100.4,56.4);
\path[fill=pwSeq] (28.92,40.46)..controls(30.15,40.78)and(31.32,40.46)..(31.91,39.52)..controls(32.5,38.58)and(32.52,37.03)..(31.87,35.93)..controls(31.23,34.82)and(29.93,34.17)..(28.7,34.62)..controls(27.46,35.07)and(26.29,36.64)..(26.34,37.9)..controls(26.4,39.17)and(27.69,40.14)..(28.92,40.46)--cycle;
\path[fill=pwDoorTrivial] (10.12,40.27)..controls(7.43,37.19)and(6.26,32.78)..(7.67,29.92)..controls(9.09,27.05)and(13.09,25.71)..(15.09,25.05)..controls(17.09,24.38)and(17.09,24.38)..(18.85,25.34)..controls(20.62,26.3)and(24.15,28.21)..(24.84,31.96)..controls(25.54,35.7)and(23.4,41.27)..(20.22,43.18)..controls(17.04,45.09)and(12.82,43.34)..(10.12,40.27)--cycle;
\path[fill=pwLock] (43.72,41.39)..controls(37.72,52.81)and(41.64,53.66)..(43.85,53.61)..controls(46.06,53.57)and(46.56,52.63)..(46.68,51.5)..controls(46.79,50.38)and(46.52,49.07)..(43.98,41.78);
\path[fill=pwSeq] (28.58,20.14)..controls(32.45,18.93)and(37.39,17.52)..(40.74,16.79)..controls(44.1,16.07)and(45.86,16.04)..(47.37,14.42)..controls(48.88,12.81)and(50.15,9.62)..(44.9,9.43)..controls(39.64,9.24)and(27.87,12.07)..(22.48,14.88)..controls(17.09,17.7)and(18.09,20.51)..(19.99,21.42)..controls(21.89,22.33)and(24.7,21.34)..(28.58,20.14)--cycle;
\path[fill=pwPencilFill] (29.11,29.67)..controls(32.03,31.48)and(33.19,33.39)..(34.02,35.43)..controls(34.85,37.48)and(35.36,39.67)..(36.27,40.74)..controls(37.18,41.81)and(38.49,41.77)..(40.21,41.98)..controls(41.94,42.19)and(44.07,42.66)..(44.21,39.85)..controls(44.35,37.03)and(42.49,30.93)..(37.58,27.83)..controls(32.66,24.72)and(24.69,24.61)..(20.71,24.55)..controls(16.74,24.48)and(16.76,24.46)..(19.12,25.3)..controls(21.48,26.15)and(26.18,27.86)..(29.11,29.67)--cycle;
\path[fill=pwCrossFill] (49.94,13.46)..controls(49.51,15.52)and(48.6,19.76)..(48.47,22.84)..controls(48.33,25.92)and(48.97,27.83)..(50.61,30.45)..controls(52.25,33.06)and(54.9,36.37)..(56.21,38.15)..controls(57.52,39.92)and(57.49,40.15)..(57.48,40.18)..controls(57.46,40.21)and(57.46,40.04)..(57.03,38.08)..controls(56.59,36.13)and(55.71,32.39)..(54.62,29.3)..controls(53.53,26.2)and(52.23,23.76)..(51.47,20.92)..controls(50.71,18.09)and(50.49,14.87)..(50.4,13.19)..controls(50.32,11.52)and(50.37,11.4)..(49.94,13.46)--cycle;
\path[fill=pwSeq] (51.44,43.46)..controls(53.36,43.43)and(55.61,43.18)..(56.71,42.02)..controls(57.8,40.87)and(57.73,38.81)..(55.71,38.09)..controls(53.7,37.36)and(49.74,37.96)..(47.86,39.01)..controls(45.98,40.07)and(46.18,41.58)..(47.07,42.43)..controls(47.95,43.29)and(49.53,43.49)..(51.44,43.46)--cycle;
\path[fill=pwZone] (55,24.32)..controls(53.8,20.62)and(52.16,17.56)..(51.04,15.37)..controls(49.91,13.18)and(49.3,11.86)..(49.5,11.1)..controls(49.69,10.33)and(50.68,10.12)..(52.01,10.07)..controls(53.34,10.02)and(55.01,10.13)..(57.23,10.17)..controls(59.45,10.22)and(62.22,10.2)..(63.8,10.53)..controls(65.38,10.85)and(65.77,11.52)..(66.22,13.87)..controls(66.67,16.23)and(67.17,20.27)..(67.83,24.42)..controls(68.48,28.56)and(69.29,32.8)..(69.69,34.89)..controls(70.1,36.99)and(70.12,36.93)..(69.75,37.54)..controls(69.39,38.14)and(68.65,39.4)..(66.88,40.42)..controls(65.1,41.44)and(62.29,42.23)..(60.51,42.4)..controls(58.72,42.57)and(57.97,42.13)..(57.67,41.08)..controls(57.37,40.02)and(57.53,38.35)..(57.24,35.35)..controls(56.94,32.35)and(56.19,28.02)..(55,24.32)--cycle;
\path[fill=pwSeq] (73.61,19.4)..controls(75.88,20.41)and(78.56,21.81)..(80.67,21.43)..controls(82.78,21.06)and(84.31,18.9)..(83.07,16.61)..controls(81.83,14.33)and(77.81,11.93)..(74.78,12)..controls(71.74,12.07)and(69.7,14.61)..(69.6,16.19)..controls(69.5,17.77)and(71.35,18.39)..(73.61,19.4)--cycle;
\path[fill=pwSeq] (77.01,36.68)..controls(79.16,35.51)and(82.78,32.85)..(83.36,30.72)..controls(83.94,28.58)and(81.48,26.96)..(78.64,27.59)..controls(75.8,28.23)and(72.59,31.12)..(71.66,33.1)..controls(70.74,35.09)and(72.12,36.16)..(73.15,36.85)..controls(74.17,37.55)and(74.86,37.85)..(77.01,36.68)--cycle;
\draw[ipeheavier] (16.2,24.2)..controls(20.2,8.2)and(80.2,8.2)..(84.2,24.2);
\draw[ipeheavier] (16.12,24.48)..controls(28.2,48.2)and(76.2,44.2)..(84.2,24.2);
\node[pwpole] at (16.42,24.38) {};
\node[pwpole] at (84.07,24.56) {};
\node[ipel] at (4.12,16.48) {$p_{1}$};
\node[ipel] at (87.23,28.63) {$p_{2}$};
\pwdisks{1.8}{65.54/13.33}
\node[ipel] at (75.27,37.86) {${\sf S}$};
\node[ipel] at (78.18,9.57) {${\sf S}$};
\pwdisks{1.8}{69.64/37,56.93/40.3}
\node[ipel] at (60.29,22.91) {${\sf F}$};
\pwdisks{1.8}{49.85/12.63,36.43/39.26}
\node[ipel] at (33.08,15.18) {${\sf S}_{1}$};
\node[ipel] at (42.53,22.76) {${\sf L}$};
\node[ipel] at (34.59,29.25) {${\sf P}$};
\node[ipel] at (47.93,45.27) {${\sf S}_1$};
\pwdisks{1.8}{43.7/40.48}
\node[ipel] at (33.94,44.73) {${\sf H}$};
\pwdisks{1.8}{24.63/34.27}
\node[ipel] at (24.7,41.64) {${\sf S}$};
\node[ipel] at (8.85,32.89) {${\sf D}_{0}$};}
\pwdeffig{IB12b}{%
\useasboundingbox (0,0) rectangle (100.4,52.4);
\path[fill=pwSeq] (29.21,36.22)..controls(30.44,36.55)and(31.62,36.22)..(32.21,35.29)..controls(32.8,34.35)and(32.81,32.79)..(32.17,31.69)..controls(31.53,30.59)and(30.23,29.93)..(28.99,30.38)..controls(27.76,30.84)and(26.58,32.4)..(26.64,33.66)..controls(26.7,34.93)and(27.98,35.9)..(29.21,36.22)--cycle;
\node[ipel] at (25,37.4) {${\sf S}$};
\path[fill=pwDoorTrivial] (9.4,36.12)..controls(6.71,33.05)and(5.53,28.64)..(6.95,25.77)..controls(8.36,22.9)and(12.36,21.57)..(14.36,20.9)..controls(16.36,20.24)and(16.36,20.24)..(18.13,21.2)..controls(19.9,22.15)and(23.43,24.07)..(24.12,27.81)..controls(24.82,31.56)and(22.68,37.13)..(19.5,39.04)..controls(16.32,40.95)and(12.1,39.2)..(9.4,36.12)--cycle;
\path[fill=pwLock] (56.94,37.47)..controls(50.94,48.89)and(54.86,49.73)..(57.06,49.69)..controls(59.27,49.64)and(59.78,48.7)..(59.89,47.58)..controls(60.01,46.45)and(59.73,45.14)..(57.2,37.86);
\path[fill=pwPencilFill] (29.11,25.67)..controls(32.03,27.48)and(33.19,29.39)..(34.02,31.43)..controls(34.85,33.48)and(35.36,35.67)..(38.55,36.94)..controls(41.74,38.21)and(47.61,38.57)..(51.66,38.64)..controls(55.72,38.7)and(57.96,38.47)..(55.37,35.66)..controls(52.78,32.85)and(45.35,27.45)..(38.1,24.49)..controls(30.85,21.53)and(23.78,21.02)..(20.26,20.75)..controls(16.74,20.48)and(16.76,20.46)..(19.12,21.3)..controls(21.48,22.15)and(26.18,23.86)..(29.11,25.67)--cycle;
\path[fill=pwSeq] (28.58,16.14)..controls(32.45,14.93)and(37.39,13.52)..(40.74,12.79)..controls(44.1,12.07)and(45.86,12.04)..(47.37,10.42)..controls(48.88,8.81)and(50.15,5.62)..(44.9,5.43)..controls(39.64,5.24)and(27.87,8.07)..(22.48,10.88)..controls(17.09,13.7)and(18.09,16.51)..(19.99,17.42)..controls(21.89,18.33)and(24.7,17.34)..(28.58,16.14)--cycle;
\path[fill=pwCrossFill] (49.94,9.46)..controls(49.51,11.52)and(48.6,15.76)..(48.47,18.84)..controls(48.33,21.92)and(48.97,23.83)..(50.61,26.45)..controls(52.25,29.06)and(54.9,32.37)..(56.21,34.15)..controls(57.52,35.92)and(57.49,36.15)..(57.48,36.18)..controls(57.46,36.21)and(57.46,36.04)..(57.03,34.08)..controls(56.59,32.13)and(55.71,28.39)..(54.62,25.3)..controls(53.53,22.2)and(52.23,19.76)..(51.47,16.92)..controls(50.71,14.09)and(50.49,10.87)..(50.4,9.19)..controls(50.32,7.52)and(50.37,7.4)..(49.94,9.46)--cycle;
\path[fill=pwZone] (55,20.32)..controls(53.8,16.62)and(52.16,13.56)..(51.04,11.37)..controls(49.91,9.18)and(49.3,7.86)..(49.5,7.1)..controls(49.69,6.33)and(50.68,6.12)..(52.01,6.07)..controls(53.34,6.02)and(55.01,6.13)..(57.23,6.17)..controls(59.45,6.22)and(62.22,6.2)..(63.8,6.53)..controls(65.38,6.85)and(65.77,7.52)..(66.22,9.87)..controls(66.67,12.23)and(67.17,16.27)..(67.83,20.42)..controls(68.48,24.56)and(69.29,28.8)..(69.69,30.89)..controls(70.1,32.99)and(70.12,32.93)..(69.75,33.54)..controls(69.39,34.14)and(68.65,35.4)..(66.88,36.42)..controls(65.1,37.44)and(62.29,38.23)..(60.51,38.4)..controls(58.72,38.57)and(57.97,38.13)..(57.67,37.08)..controls(57.37,36.02)and(57.53,34.35)..(57.24,31.35)..controls(56.94,28.35)and(56.19,24.02)..(55,20.32)--cycle;
\path[fill=pwSeq] (73.61,15.4)..controls(75.88,16.41)and(78.56,17.81)..(80.67,17.43)..controls(82.78,17.06)and(84.31,14.9)..(83.07,12.61)..controls(81.83,10.33)and(77.81,7.93)..(74.78,8)..controls(71.74,8.07)and(69.7,10.61)..(69.6,12.19)..controls(69.5,13.77)and(71.35,14.39)..(73.61,15.4)--cycle;
\path[fill=pwSeq] (77.01,32.68)..controls(79.16,31.51)and(82.78,28.85)..(83.36,26.72)..controls(83.94,24.58)and(81.48,22.96)..(78.64,23.59)..controls(75.8,24.23)and(72.59,27.12)..(71.66,29.1)..controls(70.74,31.09)and(72.12,32.16)..(73.15,32.85)..controls(74.17,33.55)and(74.86,33.85)..(77.01,32.68)--cycle;
\draw[ipeheavier] (16.2,20.2)..controls(20.2,4.2)and(80.2,4.2)..(84.2,20.2);
\draw[ipeheavier] (16.12,20.48)..controls(28.2,44.2)and(76.2,40.2)..(84.2,20.2);
\node[pwpole] at (16.42,20.38) {};
\node[pwpole] at (84.07,20.56) {};
\node[ipel] at (4.12,12.48) {$p_{1}$};
\node[ipel] at (87.23,24.63) {$p_{2}$};
\pwdisks{1.8}{65.54/9.33}
\node[ipel] at (75.27,33.86) {${\sf S}$};
\node[ipel] at (78.18,5.57) {${\sf S}$};
\pwdisks{1.8}{69.64/33,56.93/36.3}
\node[ipel] at (60.29,18.91) {${\sf F}$};
\pwdisks{1.8}{49.85/8.63,36.43/35.26}
\node[ipel] at (33.08,11.18) {${\sf S}_{1}$};
\node[ipel] at (42.53,18.76) {${\sf L}$};
\node[ipel] at (38.46,27.57) {${\sf P}$};
\node[ipel] at (61.29,40.89) {${\sf H}$};
\pwdisks{1.8}{24.04/29.79}
\node[ipel] at (8,28.66) {${\sf D}_0$};}
\pwdeffig{IB13ai}{%
\useasboundingbox (0,0) rectangle (112.95,53.91);
\path[fill=pwSeq] (38.11,42.6)..controls(39.34,42.93)and(40.51,42.6)..(41.11,41.67)..controls(41.7,40.73)and(41.71,39.17)..(41.07,38.07)..controls(40.43,36.97)and(39.13,36.31)..(37.89,36.76)..controls(36.66,37.22)and(35.48,38.78)..(35.54,40.05)..controls(35.6,41.31)and(36.88,42.28)..(38.11,42.6)--cycle;
\path[fill=pwSeq] (81.8,39.69)..controls(83.03,40.01)and(84.2,39.69)..(84.79,38.75)..controls(85.39,37.81)and(85.4,36.26)..(84.76,35.15)..controls(84.11,34.05)and(82.82,33.39)..(81.58,33.85)..controls(80.35,34.3)and(79.17,35.86)..(79.23,37.13)..controls(79.28,38.39)and(80.57,39.36)..(81.8,39.69)--cycle;
\path[fill=pwDoorTrivial] (87.56,35.36)..controls(85.64,32.75)and(85.39,32.1)..(86.48,30.61)..controls(87.57,29.12)and(89.98,26.78)..(91.55,26.17)..controls(93.11,25.56)and(93.83,26.67)..(96.17,27.93)..controls(98.51,29.19)and(102.49,30.6)..(102.85,33.82)..controls(103.21,37.04)and(99.96,42.08)..(96.53,42.31)..controls(93.1,42.55)and(89.49,37.97)..(87.56,35.36)--cycle;
\node[ipel] at (89.94,32.01) {${\sf D}_0$};
\path[fill=pwDoorTrivial] (19.02,42.22)..controls(16.32,39.14)and(15.15,34.74)..(16.57,31.87)..controls(17.98,29)and(21.98,27.67)..(23.98,27)..controls(25.98,26.33)and(25.98,26.33)..(27.75,27.29)..controls(29.51,28.25)and(33.04,30.17)..(33.74,33.91)..controls(34.44,37.65)and(32.3,43.23)..(29.12,45.14)..controls(25.94,47.05)and(21.71,45.3)..(19.02,42.22)--cycle;
\path[fill=pwLock] (62.35,43.41)..controls(56.53,51.19)and(58.75,51.89)..(60.44,52.13)..controls(62.14,52.37)and(63.31,52.16)..(63.97,51.41)..controls(64.62,50.66)and(64.77,49.38)..(62.61,43.8);
\path[fill=pwZone] (59.47,31.62)..controls(57.56,28.69)and(54.42,26.47)..(51.59,24.33)..controls(48.77,22.18)and(46.27,20.09)..(44.81,17.85)..controls(43.35,15.61)and(42.93,13.21)..(45.51,11.91)..controls(48.08,10.6)and(53.65,10.39)..(61.11,10.31)..controls(68.56,10.23)and(77.9,10.28)..(83.66,12.87)..controls(89.43,15.45)and(91.61,20.57)..(92.58,23.11)..controls(93.56,25.64)and(93.32,25.59)..(91.2,25.06)..controls(89.07,24.53)and(85.06,23.53)..(80.51,23.52)..controls(75.97,23.51)and(70.89,24.5)..(67.8,27.74)..controls(64.71,30.98)and(63.6,36.48)..(63.09,39.2)..controls(62.58,41.93)and(62.65,41.89)..(62.36,40.04)..controls(62.06,38.2)and(61.38,34.55)..(59.47,31.62)--cycle;
\path[fill=pwPencilFill] (66.03,33.2)..controls(64.29,36.13)and(63.11,39.81)..(63.12,41.79)..controls(63.13,43.77)and(64.33,44.05)..(67.67,43.68)..controls(71,43.32)and(76.46,42.3)..(78.25,41.15)..controls(80.04,40.01)and(78.14,38.75)..(78.26,36.64)..controls(78.37,34.52)and(80.49,31.56)..(83.42,29.51)..controls(86.35,27.45)and(90.1,26.29)..(91.84,25.81)..controls(93.57,25.33)and(93.31,25.53)..(89.74,25.66)..controls(86.16,25.8)and(79.28,25.86)..(74.68,26.98)..controls(70.08,28.1)and(67.77,30.27)..(66.03,33.2)--cycle;
\path[fill=pwSeq] (35.23,22.18)..controls(37.18,21.47)and(38.28,21.04)..(39.23,20.47)..controls(40.17,19.91)and(40.96,19.22)..(41.34,17.81)..controls(41.72,16.39)and(41.7,14.26)..(38.86,13.92)..controls(36.01,13.57)and(30.34,15.01)..(28,17.13)..controls(25.67,19.26)and(26.66,22.07)..(28.56,22.98)..controls(30.46,23.89)and(33.27,22.9)..(35.23,22.18)--cycle;
\path[fill=pwPencilFill] (36,30.35)..controls(39.33,32.89)and(42.3,37.04)..(43.65,39.48)..controls(45,41.93)and(44.72,42.67)..(47.42,43.23)..controls(50.13,43.78)and(55.82,44.16)..(58.87,43.89)..controls(61.92,43.62)and(62.32,42.71)..(62.09,40.69)..controls(61.86,38.67)and(61,35.53)..(58.08,32.84)..controls(55.17,30.15)and(50.2,27.91)..(44.39,26.85)..controls(38.58,25.79)and(31.94,25.93)..(28.62,25.98)..controls(25.31,26.04)and(25.33,26.01)..(27.17,26.46)..controls(29.01,26.91)and(32.68,27.82)..(36,30.35)--cycle;
\draw[ipeheavier] (24.77,25.76)..controls(28.77,9.76)and(88.77,9.76)..(92.77,25.76);
\draw[ipeheavier] (24.69,26.04)..controls(36.77,49.76)and(84.77,45.76)..(92.77,25.76);
\node[pwpole] at (24.99,25.93) {};
\node[pwpole] at (92.65,26.12) {};
\node[ipel] at (12.69,18.04) {$p_{1}$};
\pwdisks{1.8}{45/40.82,62.41/42.06}
\node[ipel] at (69.23,30.75) {${\sf P}$};
\pwdisks{1.8}{77.23/38.88}
\node[ipel] at (27.38,10.13) {${\sf S}$};
\node[ipel] at (46.8,31.7) {${\sf P}$};
\node[ipel] at (48.75,4.73) {${\sf seq}_{\geq 1}({\sf LHS})$};
\node[ipel] at (66.09,45.74) {${\sf H}$};
\node[ipel] at (98.03,20.05) {$p_{2}$};
\pwdisks{1.8}{33.54/35.87}
\node[ipel] at (33.9,43.78) {${\sf S}$};
\pwdisks{1.8}{86.59/33.65}
\node[ipel] at (80.42,41.48) {${\sf S}$};
\node[ipel] at (17.53,34.32) {${\sf D}_0$};}
\pwdeffig{IB13aiix}{%
\useasboundingbox (0,0) rectangle (112.95,54.05);
\path[fill=pwLock] (76.27,39.08)..controls(75.43,45.49)and(76.77,47.67)..(78.09,48.33)..controls(79.4,49)and(80.68,48.14)..(80.79,46.79)..controls(80.91,45.44)and(79.85,43.59)..(76.53,39.47);
\path[fill=pwSeq] (72.13,42.76)..controls(72.88,42.78)and(73.65,42.04)..(73.72,41.07)..controls(73.8,40.1)and(73.18,38.91)..(72.46,38.51)..controls(71.75,38.12)and(70.93,38.52)..(70.48,39.1)..controls(70.03,39.68)and(69.95,40.43)..(70.28,41.19)..controls(70.62,41.96)and(71.37,42.74)..(72.13,42.76)--cycle;
\path[fill=pwSeq] (87.25,36.6)..controls(88.13,36.58)and(89.13,35.76)..(89.2,34.8)..controls(89.28,33.83)and(88.42,32.71)..(87.59,32.35)..controls(86.75,32)and(85.93,32.4)..(85.48,32.98)..controls(85.03,33.56)and(84.95,34.31)..(85.29,35.07)..controls(85.62,35.84)and(86.37,36.62)..(87.25,36.6)--cycle;
\path[fill=pwSeq] (33.38,38.05)..controls(34.28,38.2)and(35.2,37.74)..(35.53,36.68)..controls(35.86,35.61)and(35.61,33.95)..(34.95,33.39)..controls(34.3,32.84)and(33.24,33.4)..(32.46,34.07)..controls(31.68,34.75)and(31.18,35.55)..(31.38,36.34)..controls(31.57,37.13)and(32.47,37.9)..(33.38,38.05)--cycle;
\path[fill=pwDoorTrivial] (90.29,33.13)..controls(88.33,30.63)and(88.13,29.54)..(88.78,28.22)..controls(89.42,26.9)and(90.91,25.34)..(92.01,25.12)..controls(93.11,24.9)and(93.83,26.02)..(96.17,27.28)..controls(98.51,28.54)and(102.49,29.94)..(103.35,32.67)..controls(104.21,35.39)and(101.96,39.43)..(98.97,39.49)..controls(95.98,39.55)and(92.25,35.63)..(90.29,33.13)--cycle;
\path[fill=pwDoorTrivial] (18.47,39.83)..controls(16.32,38.49)and(15.15,34.08)..(16.57,31.22)..controls(17.98,28.35)and(21.98,27.01)..(23.98,26.35)..controls(25.98,25.68)and(25.98,25.68)..(27.18,26.52)..controls(28.39,27.36)and(30.79,29.05)..(30.94,31.06)..controls(31.09,33.07)and(28.98,35.4)..(26.36,37.43)..controls(23.75,39.46)and(20.62,41.17)..(18.47,39.83)--cycle;
\path[fill=pwZone] (57.96,22.28)..controls(56.78,18.69)and(55.15,16.3)..(54.19,15.09)..controls(53.24,13.88)and(52.95,13.86)..(53.07,13.3)..controls(53.2,12.75)and(53.74,11.65)..(54.8,11.14)..controls(55.86,10.62)and(57.43,10.68)..(60.47,10.91)..controls(63.51,11.13)and(68.02,11.51)..(70.59,12.06)..controls(73.16,12.6)and(73.79,13.3)..(74.06,13.57)..controls(74.33,13.84)and(74.24,13.67)..(73.29,16.26)..controls(72.34,18.85)and(70.53,24.19)..(69.43,28.78)..controls(68.34,33.38)and(67.96,37.21)..(67.77,39.07)..controls(67.57,40.93)and(67.55,40.82)..(67.42,41.32)..controls(67.3,41.83)and(67.08,42.94)..(66.07,43.33)..controls(65.06,43.72)and(63.27,43.39)..(62.15,43.3)..controls(61.03,43.21)and(60.59,43.37)..(59.91,43.11)..controls(59.24,42.85)and(58.34,42.18)..(58.43,40.84)..controls(58.52,39.49)and(59.58,37.47)..(59.74,34.07)..controls(59.9,30.67)and(59.15,25.88)..(57.96,22.28)--cycle;
\path[fill=pwCrossFill] (52.36,14.45)..controls(51.74,16.15)and(50.47,19.67)..(50.82,23.23)..controls(51.17,26.78)and(53.14,30.39)..(54.61,33.49)..controls(56.09,36.58)and(57.08,39.17)..(57.55,40.45)..controls(58.02,41.73)and(57.97,41.71)..(57.94,41.69)..controls(57.91,41.66)and(57.9,41.62)..(57.79,40.19)..controls(57.67,38.75)and(57.46,35.93)..(56.93,32.73)..controls(56.39,29.53)and(55.54,25.95)..(54.82,22.59)..controls(54.11,19.24)and(53.53,16.1)..(53.25,14.48)..controls(52.97,12.85)and(52.98,12.75)..(52.36,14.45)--cycle;
\path[fill=pwSeq] (53.33,43.85)..controls(54.89,43.91)and(55.96,43.83)..(56.72,42.86)..controls(57.49,41.89)and(57.96,40.03)..(56.44,38.93)..controls(54.91,37.84)and(51.4,37.5)..(49.6,38.37)..controls(47.8,39.24)and(47.71,41.32)..(48.7,42.45)..controls(49.69,43.59)and(51.76,43.79)..(53.33,43.85)--cycle;
\path[fill=pwPencilFill] (73.83,32.81)..controls(74.06,35.5)and(75.34,37.84)..(76.51,39.04)..controls(77.67,40.24)and(78.72,40.29)..(79.89,39.51)..controls(81.05,38.72)and(82.33,37.11)..(82.42,36.08)..controls(82.51,35.06)and(81.4,34.62)..(81.82,33.13)..controls(82.23,31.64)and(84.17,29.1)..(86.36,27.59)..controls(88.55,26.09)and(91,25.63)..(92.09,25.5)..controls(93.18,25.37)and(92.92,25.57)..(89.88,25.38)..controls(86.85,25.19)and(81.04,24.62)..(77.73,25.85)..controls(74.42,27.08)and(73.59,30.12)..(73.83,32.81)--cycle;
\path[fill=pwLock] (45.73,39.8)..controls(41.19,45.96)and(42.55,48.37)..(44.03,49.1)..controls(45.52,49.83)and(47.14,48.89)..(47.72,47.58)..controls(48.3,46.27)and(47.84,44.6)..(45.99,40.19);
\path[fill=pwSeq] (36.8,20.98)..controls(40.33,19.72)and(44.58,18.19)..(47.1,17.36)..controls(49.61,16.53)and(50.39,16.41)..(51.37,15.16)..controls(52.35,13.92)and(53.55,11.55)..(49.13,11.47)..controls(44.72,11.38)and(34.69,13.59)..(30.18,16.1)..controls(25.67,18.61)and(26.66,21.42)..(28.56,22.33)..controls(30.46,23.24)and(33.27,22.24)..(36.8,20.98)--cycle;
\path[fill=pwPencilFill] (34.74,29.25)..controls(36.97,30.62)and(37.85,32.1)..(38.17,33.61)..controls(38.49,35.12)and(38.25,36.66)..(38.13,37.75)..controls(38,38.85)and(37.99,39.5)..(39.82,40.34)..controls(41.65,41.18)and(45.32,42.22)..(46.4,39.79)..controls(47.47,37.36)and(45.95,31.45)..(42,28.48)..controls(38.05,25.5)and(31.67,25.45)..(28.49,25.42)..controls(25.31,25.38)and(25.33,25.36)..(27.13,25.98)..controls(28.93,26.61)and(32.51,27.87)..(34.74,29.25)--cycle;
\path[fill=pwSeq] (82.18,20.3)..controls(84.45,21.31)and(87.13,22.72)..(89.24,22.34)..controls(91.35,21.96)and(92.89,19.8)..(91.64,17.52)..controls(90.4,15.23)and(86.38,12.83)..(83.35,12.9)..controls(80.32,12.97)and(78.27,15.52)..(78.17,17.1)..controls(78.07,18.68)and(79.92,19.29)..(82.18,20.3)--cycle;
\draw[ipeheavier] (24.77,25.1)..controls(28.77,9.1)and(88.77,9.1)..(92.77,25.1);
\draw[ipeheavier] (24.69,25.38)..controls(36.77,49.1)and(84.77,45.1)..(92.77,25.1);
\node[pwpole] at (24.99,25.28) {};
\node[pwpole] at (92.65,25.46) {};
\node[ipel] at (12.69,17.38) {$p_{1}$};
\pwdisks{1.8}{74.11/14.23}
\node[ipel] at (86.75,10.48) {${\sf S}$};
\pwdisks{1.8}{38.1/37.88}
\node[ipel] at (39,29.94) {${\sf P}$};
\pwdisks{1.8}{45.87/40.39,57.24/41.71}
\node[ipel] at (49.08,46.13) {${\sf S}_1$};
\pwdisks{1.8}{83.14/35.37,75.92/38.6,52.79/13.57,67.78/40.86}
\node[ipel] at (61.08,22.84) {${\sf F}$};
\node[ipel] at (69.52,43.89) {${\sf S}$};
\node[ipel] at (75.66,27.51) {${\sf P}$};
\node[ipel] at (34.65,43.18) {${\sf H}$};
\node[ipel] at (27.05,9.47) {${\sf S}_{1}$};
\node[ipel] at (43.98,20.76) {${\sf L}$};
\node[ipel] at (96.46,20.4) {$p_{2}$};
\pwdisks{1.8}{30.22/32.73}
\node[ipel] at (93.85,30.11) {${\sf D}_0$};
\node[ipel] at (26.52,38.97) {${\sf S}$};
\pwdisks{1.8}{89.11/30.85}
\node[ipel] at (87.63,37.48) {${\sf S}$};
\node[ipel] at (82.76,46.12) {${\sf H}$};
\node[ipel] at (15.73,31.37) {${\sf D}_0$};}
\pwdeffig{IB13aiixx}{%
\useasboundingbox (0,0) rectangle (112.95,54.06);
\path[fill=pwSeq] (86.72,35.97)..controls(87.35,35.91)and(88.24,35.39)..(88.35,34.3)..controls(88.46,33.21)and(87.8,31.55)..(86.99,30.93)..controls(86.19,30.3)and(85.23,30.7)..(84.93,31.59)..controls(84.64,32.48)and(85.01,33.85)..(85.37,34.74)..controls(85.74,35.62)and(86.1,36.03)..(86.72,35.97)--cycle;
\path[fill=pwLock] (75.96,38.35)..controls(75.4,45.59)and(77.04,46.03)..(78.16,46.13)..controls(79.29,46.23)and(79.89,45.99)..(80.05,45.1)..controls(80.21,44.21)and(79.91,42.68)..(75.94,38.46);
\path[fill=pwSeq] (72.32,42.98)..controls(72.94,42.92)and(73.83,42.39)..(73.94,41.3)..controls(74.06,40.22)and(73.4,38.56)..(72.59,37.93)..controls(71.78,37.31)and(70.82,37.71)..(70.53,38.6)..controls(70.23,39.48)and(70.6,40.85)..(70.97,41.74)..controls(71.33,42.63)and(71.69,43.04)..(72.32,42.98)--cycle;
\path[fill=pwSeq] (33.28,38.92)..controls(34.39,38.68)and(35.27,38.16)..(35.49,37.05)..controls(35.71,35.95)and(35.25,34.27)..(34.2,33.65)..controls(33.16,33.03)and(31.51,33.46)..(30.64,34.55)..controls(29.76,35.63)and(29.65,37.37)..(30.25,38.25)..controls(30.86,39.13)and(32.18,39.17)..(33.28,38.92)--cycle;
\path[fill=pwDoorTrivial] (90.05,34.11)..controls(88.86,31.38)and(88.46,30.44)..(89.08,29.05)..controls(89.7,27.66)and(91.35,25.83)..(92.53,25.47)..controls(93.72,25.11)and(94.43,26.22)..(96.78,27.48)..controls(99.12,28.74)and(103.09,30.15)..(103.1,33.24)..controls(103.1,36.33)and(99.14,41.11)..(96.18,41.24)..controls(93.21,41.37)and(91.24,36.85)..(90.05,34.11)--cycle;
\path[fill=pwDoorTrivial] (16.49,39.03)..controls(14.27,36.93)and(13.6,32.93)..(15.26,30.26)..controls(16.92,27.59)and(20.92,26.26)..(22.92,25.59)..controls(24.92,24.93)and(24.92,24.93)..(26.21,25.11)..controls(27.49,25.3)and(30.05,25.67)..(30.28,28.44)..controls(30.5,31.21)and(28.39,36.37)..(25.44,38.85)..controls(22.5,41.33)and(18.72,41.13)..(16.49,39.03)--cycle;
\path[fill=pwCrossFill] (52.13,14.53)..controls(51.28,16.31)and(49.55,19.97)..(48.81,23.83)..controls(48.07,27.68)and(48.31,31.73)..(48,34.55)..controls(47.69,37.38)and(46.83,38.98)..(46.38,39.82)..controls(45.94,40.67)and(45.91,40.75)..(45.93,40.84)..controls(45.95,40.93)and(46.02,41.02)..(47.2,39.64)..controls(48.38,38.27)and(50.67,35.43)..(51.79,32.7)..controls(52.9,29.97)and(52.85,27.35)..(52.85,24.08)..controls(52.85,20.81)and(52.9,16.89)..(52.93,14.87)..controls(52.97,12.85)and(52.98,12.75)..(52.13,14.53)--cycle;
\path[fill=pwZone] (55.26,23.33)..controls(54.75,19.75)and(54.14,16.83)..(53.69,15.35)..controls(53.24,13.88)and(52.95,13.86)..(53.07,13.3)..controls(53.2,12.75)and(53.74,11.65)..(54.8,11.14)..controls(55.86,10.62)and(57.43,10.68)..(60.47,10.91)..controls(63.51,11.13)and(68.02,11.51)..(70.59,12.06)..controls(73.16,12.6)and(73.79,13.3)..(74.06,13.57)..controls(74.33,13.84)and(74.24,13.67)..(73.29,16.26)..controls(72.34,18.85)and(70.53,24.19)..(69.43,28.78)..controls(68.34,33.38)and(67.96,37.21)..(67.77,39.07)..controls(67.57,40.93)and(67.55,40.82)..(67.42,41.32)..controls(67.3,41.83)and(67.08,42.94)..(63.82,43.33)..controls(60.56,43.73)and(54.28,43.41)..(50.89,42.89)..controls(47.5,42.37)and(47,41.65)..(46.78,41.25)..controls(46.57,40.85)and(46.63,40.76)..(48.31,39.84)..controls(49.99,38.91)and(53.29,37.14)..(54.73,34.14)..controls(56.18,31.14)and(55.77,26.9)..(55.26,23.33)--cycle;
\path[fill=pwPencilFill] (73.83,32.81)..controls(74.06,35.5)and(75.34,37.84)..(76.51,39.04)..controls(77.67,40.24)and(78.72,40.29)..(80.05,39.78)..controls(81.37,39.26)and(82.96,38.19)..(83.05,37.16)..controls(83.14,36.14)and(81.72,35.16)..(81.98,33.4)..controls(82.23,31.64)and(84.17,29.1)..(86.36,27.59)..controls(88.55,26.09)and(91,25.63)..(92.09,25.5)..controls(93.18,25.37)and(92.92,25.57)..(89.88,25.38)..controls(86.85,25.19)and(81.04,24.62)..(77.73,25.85)..controls(74.42,27.08)and(73.59,30.12)..(73.83,32.81)--cycle;
\path[fill=pwLock] (45.73,39.8)..controls(41.19,45.96)and(42.55,48.37)..(44.03,49.1)..controls(45.52,49.83)and(47.14,48.89)..(47.72,47.58)..controls(48.3,46.27)and(47.84,44.6)..(45.99,40.19);
\path[fill=pwSeq] (36.8,20.98)..controls(40.33,19.72)and(44.58,18.19)..(47.1,17.36)..controls(49.61,16.53)and(50.39,16.41)..(51.37,15.16)..controls(52.35,13.92)and(53.55,11.55)..(49.13,11.47)..controls(44.71,11.38)and(34.69,13.59)..(30.18,16.1)..controls(25.67,18.61)and(26.66,21.42)..(28.56,22.33)..controls(30.46,23.24)and(33.27,22.24)..(36.8,20.98)--cycle;
\path[fill=pwPencilFill] (34.74,29.25)..controls(36.97,30.62)and(37.85,32.1)..(38.17,33.61)..controls(38.49,35.12)and(38.25,36.66)..(38.13,37.75)..controls(38,38.85)and(37.99,39.5)..(39.82,40.34)..controls(41.65,41.18)and(45.32,42.22)..(46.4,39.79)..controls(47.47,37.36)and(45.95,31.45)..(42,28.48)..controls(38.05,25.5)and(31.67,25.45)..(28.49,25.42)..controls(25.31,25.38)and(25.33,25.36)..(27.13,25.98)..controls(28.93,26.61)and(32.51,27.87)..(34.74,29.25)--cycle;
\path[fill=pwSeq] (82.18,20.3)..controls(84.45,21.31)and(87.13,22.72)..(89.24,22.34)..controls(91.35,21.96)and(92.89,19.8)..(91.64,17.52)..controls(90.4,15.23)and(86.38,12.83)..(83.35,12.9)..controls(80.32,12.97)and(78.27,15.52)..(78.17,17.1)..controls(78.07,18.68)and(79.92,19.29)..(82.18,20.3)--cycle;
\draw[ipeheavier] (24.77,25.1)..controls(28.77,9.1)and(88.77,9.1)..(92.77,25.1);
\draw[ipeheavier] (24.69,25.38)..controls(36.77,49.1)and(84.77,45.1)..(92.77,25.1);
\node[pwpole] at (24.99,25.28) {};
\node[pwpole] at (92.65,25.46) {};
\node[ipel] at (12.69,17.38) {$p_{1}$};
\pwdisks{1.8}{74.11/14.23}
\node[ipel] at (86.75,10.48) {${\sf S}$};
\pwdisks{1.8}{38.1/37.88}
\node[ipel] at (39,29.94) {${\sf P}$};
\pwdisks{1.8}{45.87/40.39,83.14/35.37,75.92/38.6,52.79/13.57,67.78/40.86}
\node[ipel] at (61.08,22.84) {${\sf F}$};
\node[ipel] at (69.52,43.89) {${\sf S}$};
\node[ipel] at (75.66,27.51) {${\sf P}$};
\node[ipel] at (34.65,43.18) {${\sf H}$};
\node[ipel] at (27.92,9.59) {${\sf S}_{1}$};
\node[ipel] at (42.48,20.31) {${\sf L}$};
\node[ipel] at (97.73,17.77) {$p_{2}$};
\pwdisks{1.8}{29.31/32.14,89.35/30.31}
\node[ipel] at (85.38,38.41) {${\sf S}$};
\node[ipel] at (26.63,39.82) {${\sf S}$};
\node[ipel] at (78.69,46.14) {${\sf H}$};
\node[ipel] at (14.47,31.47) {${\sf D}_0$};
\node[ipel] at (91.92,29.6) {${\sf D}_0$};}
\pwdeffig{IB13aiixxx}{%
\useasboundingbox (0,0) rectangle (112.95,53.26);
\path[fill=pwSeq] (86.01,36.03)..controls(86.82,36.82)and(87.69,36.62)..(88.28,36)..controls(88.86,35.39)and(89.16,34.36)..(88.35,33.57)..controls(87.54,32.78)and(85.61,32.24)..(85.02,32.85)..controls(84.44,33.47)and(85.19,35.25)..(86.01,36.03)--cycle;
\path[fill=pwSeq] (32.56,37.07)..controls(33.82,37.56)and(34.98,37.39)..(35.35,36.42)..controls(35.73,35.46)and(35.33,33.71)..(34.07,33.22)..controls(32.81,32.73)and(30.7,33.5)..(30.32,34.46)..controls(29.94,35.43)and(31.3,36.58)..(32.56,37.07)--cycle;
\path[fill=pwDoorTrivial] (90.16,33.89)..controls(88.77,31.21)and(88.51,30.21)..(89.16,28.85)..controls(89.81,27.48)and(91.37,25.74)..(92.5,25.43)..controls(93.63,25.12)and(94.35,26.24)..(96.69,27.5)..controls(99.04,28.76)and(103.01,30.16)..(103.27,33.16)..controls(103.53,36.15)and(100.08,40.74)..(97.09,40.84)..controls(94.09,40.95)and(91.56,36.58)..(90.16,33.89)--cycle;
\path[fill=pwDoorTrivial] (16.57,39.56)..controls(15.18,37.75)and(14.01,33.35)..(15.43,30.48)..controls(16.84,27.61)and(20.84,26.28)..(22.84,25.61)..controls(24.84,24.94)and(24.84,24.94)..(26.13,26.14)..controls(27.43,27.33)and(30.01,29.71)..(29.4,32.18)..controls(28.79,34.65)and(24.99,37.21)..(22.28,38.89)..controls(19.57,40.56)and(17.96,41.36)..(16.57,39.56)--cycle;
\path[fill=pwCrossFill] (52.13,14.53)..controls(51.28,16.31)and(49.55,19.97)..(48.81,23.83)..controls(48.07,27.68)and(48.31,31.73)..(48,34.55)..controls(47.69,37.38)and(46.83,38.98)..(46.38,39.82)..controls(45.94,40.67)and(45.91,40.75)..(45.93,40.84)..controls(45.95,40.93)and(46.02,41.02)..(47.2,39.64)..controls(48.38,38.27)and(50.67,35.43)..(51.79,32.7)..controls(52.9,29.97)and(52.85,27.35)..(52.85,24.08)..controls(52.85,20.81)and(52.9,16.89)..(52.93,14.87)..controls(52.97,12.85)and(52.98,12.75)..(52.13,14.53)--cycle;
\path[fill=pwZone] (54.82,23.47)..controls(54.75,19.75)and(54.14,16.83)..(53.69,15.35)..controls(53.24,13.88)and(52.95,13.86)..(53.07,13.3)..controls(53.2,12.75)and(53.74,11.65)..(54.8,11.14)..controls(55.86,10.62)and(57.43,10.68)..(60.47,10.91)..controls(63.51,11.13)and(68.02,11.51)..(70.59,12.06)..controls(73.16,12.6)and(73.79,13.3)..(74.06,13.57)..controls(74.33,13.84)and(74.24,13.67)..(73.63,15.77)..controls(73.03,17.87)and(71.91,22.24)..(71.72,26.65)..controls(71.52,31.05)and(72.25,35.48)..(72.74,37.69)..controls(73.22,39.91)and(73.47,39.91)..(72.93,40.41)..controls(72.38,40.91)and(71.04,41.92)..(68.77,42.53)..controls(66.5,43.15)and(63.31,43.37)..(59.69,43.4)..controls(56.07,43.43)and(52.03,43.25)..(49.76,42.81)..controls(47.5,42.37)and(47,41.65)..(46.78,41.25)..controls(46.57,40.85)and(46.63,40.76)..(47.87,39.98)..controls(49.12,39.19)and(51.54,37.7)..(52.98,34.7)..controls(54.42,31.7)and(54.9,27.18)..(54.82,23.47)--cycle;
\path[fill=pwPencilFill] (73.06,33.07)..controls(72.78,35.76)and(73.15,37.97)..(73.35,39.37)..controls(73.56,40.77)and(73.61,41.35)..(75.6,40.99)..controls(77.59,40.63)and(81.53,39.33)..(82.63,38.04)..controls(83.74,36.75)and(82.02,35.47)..(82.13,33.55)..controls(82.23,31.64)and(84.17,29.1)..(86.36,27.59)..controls(88.55,26.09)and(91,25.63)..(92.09,25.5)..controls(93.18,25.37)and(92.92,25.57)..(89.88,25.38)..controls(86.85,25.19)and(81.04,24.62)..(77.67,25.92)..controls(74.29,27.21)and(73.35,30.38)..(73.06,33.07)--cycle;
\path[fill=pwLock] (45.73,39.8)..controls(41.19,45.96)and(42.55,48.37)..(44.03,49.1)..controls(45.52,49.83)and(47.14,48.89)..(47.72,47.58)..controls(48.3,46.27)and(47.84,44.6)..(45.99,40.19);
\path[fill=pwSeq] (36.8,20.98)..controls(40.33,19.72)and(44.58,18.19)..(47.1,17.36)..controls(49.61,16.53)and(50.39,16.41)..(51.37,15.16)..controls(52.35,13.92)and(53.55,11.55)..(49.13,11.47)..controls(44.71,11.38)and(34.69,13.59)..(30.18,16.1)..controls(25.67,18.61)and(26.66,21.42)..(28.56,22.33)..controls(30.46,23.24)and(33.27,22.24)..(36.8,20.98)--cycle;
\path[fill=pwPencilFill] (34.74,29.25)..controls(36.97,30.62)and(37.85,32.1)..(38.17,33.61)..controls(38.49,35.12)and(38.25,36.66)..(38.13,37.75)..controls(38,38.85)and(37.99,39.5)..(39.82,40.34)..controls(41.65,41.18)and(45.32,42.22)..(46.4,39.79)..controls(47.47,37.36)and(45.95,31.45)..(42,28.48)..controls(38.05,25.5)and(31.67,25.45)..(28.49,25.42)..controls(25.31,25.38)and(25.33,25.36)..(27.13,25.98)..controls(28.93,26.61)and(32.51,27.87)..(34.74,29.25)--cycle;
\path[fill=pwSeq] (82.18,20.3)..controls(84.45,21.31)and(87.13,22.72)..(89.24,22.34)..controls(91.35,21.96)and(92.89,19.8)..(91.64,17.52)..controls(90.4,15.23)and(86.38,12.83)..(83.35,12.9)..controls(80.32,12.97)and(78.27,15.52)..(78.17,17.1)..controls(78.07,18.68)and(79.92,19.29)..(82.18,20.3)--cycle;
\draw[ipeheavier] (24.77,25.1)..controls(28.77,9.1)and(88.77,9.1)..(92.77,25.1);
\draw[ipeheavier] (24.69,25.38)..controls(36.77,49.1)and(84.77,45.1)..(92.77,25.1);
\node[pwpole] at (24.99,25.28) {};
\node[pwpole] at (92.65,25.46) {};
\node[ipel] at (12.69,17.38) {$p_{1}$};
\pwdisks{1.8}{74.11/14.23}
\node[ipel] at (86.75,10.48) {${\sf S}$};
\pwdisks{1.8}{38.1/37.88}
\node[ipel] at (39,29.94) {${\sf P}$};
\pwdisks{1.8}{45.87/40.39,52.79/13.57}
\node[ipel] at (61.08,22.84) {${\sf F}_1$};
\node[ipel] at (75.66,27.51) {${\sf P}$};
\node[ipel] at (34.65,43.18) {${\sf H}$};
\pwdisks{1.8}{73.42/39.62}
\node[ipel] at (27.85,8.78) {${\sf S}_{1}$};
\node[ipel] at (42.75,20.61) {${\sf L}$};
\node[ipel] at (98.32,19.58) {$p_{2}$};
\pwdisks{1.8}{29.03/31.81,82.4/35.86,88.99/30.98}
\node[ipel] at (27.39,38.24) {${\sf S}$};
\node[ipel] at (84.87,36.9) {${\sf S}$};
\node[ipel] at (14.12,31.94) {${\sf D}_0$};
\node[ipel] at (91.84,31.85) {${\sf D}_0$};}
\pwdeffig{IB13bi}{%
\useasboundingbox (0,0) rectangle (112.95,54.05);
\path[fill=pwSeq] (85.28,19.05)..controls(85.99,19.26)and(86.96,18.74)..(87.82,17.37)..controls(88.69,15.99)and(89.45,13.75)..(89.04,12.6)..controls(88.64,11.46)and(87.08,11.4)..(85.99,12.31)..controls(84.91,13.23)and(84.3,15.11)..(84.22,16.52)..controls(84.14,17.92)and(84.58,18.85)..(85.28,19.05)--cycle;
\path[fill=pwSeq] (32.12,40.26)..controls(32.89,40.76)and(33.5,40.93)..(34.13,39.6)..controls(34.75,38.27)and(35.39,35.44)..(34.93,33.99)..controls(34.47,32.55)and(32.9,32.49)..(31.82,33.4)..controls(30.73,34.32)and(30.13,36.2)..(30.28,37.56)..controls(30.44,38.92)and(31.36,39.75)..(32.12,40.26)--cycle;
\path[fill=pwDoorTrivial] (93.96,24.85)..controls(90.3,24.87)and(88.27,22.25)..(89.37,19.39)..controls(90.46,16.54)and(94.7,13.46)..(97.13,11.9)..controls(99.56,10.34)and(100.19,10.31)..(101.31,10.85)..controls(102.43,11.39)and(104.03,12.51)..(105.26,14.04)..controls(106.49,15.58)and(107.35,17.54)..(105.13,19.85)..controls(102.91,22.16)and(97.62,24.82)..(93.96,24.85)--cycle;
\path[fill=pwDoorTrivial] (17.33,40.61)..controls(15.13,38.06)and(13.96,33.66)..(15.38,30.79)..controls(16.79,27.92)and(20.79,26.59)..(22.79,25.92)..controls(24.79,25.26)and(24.79,25.26)..(25.94,25.36)..controls(27.08,25.46)and(29.37,25.66)..(29.57,28.88)..controls(29.77,32.09)and(27.88,38.31)..(25.32,41.08)..controls(22.76,43.84)and(19.53,43.16)..(17.33,40.61)--cycle;
\path[fill=pwSeq] (70.51,16.9)..controls(71.86,17.01)and(72.48,17.04)..(73.05,16.08)..controls(73.62,15.12)and(74.13,13.18)..(72.83,12.03)..controls(71.53,10.88)and(68.41,10.53)..(66.81,11.39)..controls(65.21,12.25)and(65.12,14.32)..(66.11,15.46)..controls(67.1,16.59)and(69.17,16.79)..(70.51,16.9)--cycle;
\path[fill=pwLock] (76.16,15.15)..controls(80.48,8.84)and(79.04,6.47)..(77.53,5.8)..controls(76.02,5.12)and(74.44,6.12)..(73.9,7.45)..controls(73.37,8.78)and(73.88,10.43)..(75.88,14.77);
\path[fill=pwZone] (57.96,22.28)..controls(56.78,18.69)and(55.15,16.3)..(54.19,15.09)..controls(53.24,13.88)and(52.95,13.86)..(53.07,13.3)..controls(53.2,12.75)and(53.74,11.65)..(54.8,11.14)..controls(55.86,10.62)and(57.43,10.68)..(58.71,10.66)..controls(59.99,10.64)and(60.97,10.53)..(61.84,11.19)..controls(62.71,11.84)and(63.47,13.26)..(64.09,14.96)..controls(64.71,16.66)and(65.19,18.63)..(65.94,21.11)..controls(66.69,23.58)and(67.7,26.56)..(68.02,29.97)..controls(68.34,33.38)and(67.96,37.21)..(67.77,39.07)..controls(67.57,40.93)and(67.55,40.82)..(67.42,41.32)..controls(67.3,41.83)and(67.08,42.94)..(66.07,43.33)..controls(65.06,43.72)and(63.27,43.39)..(62.15,43.3)..controls(61.03,43.21)and(60.59,43.37)..(59.91,43.11)..controls(59.24,42.85)and(58.34,42.18)..(58.43,40.84)..controls(58.52,39.49)and(59.58,37.47)..(59.74,34.07)..controls(59.9,30.67)and(59.15,25.88)..(57.96,22.28)--cycle;
\path[fill=pwCrossFill] (52.36,14.45)..controls(51.74,16.15)and(50.47,19.67)..(50.82,23.23)..controls(51.17,26.78)and(53.14,30.39)..(54.61,33.49)..controls(56.09,36.58)and(57.08,39.17)..(57.55,40.45)..controls(58.02,41.73)and(57.97,41.71)..(57.94,41.69)..controls(57.91,41.66)and(57.9,41.62)..(57.79,40.19)..controls(57.67,38.75)and(57.46,35.93)..(56.93,32.73)..controls(56.39,29.53)and(55.54,25.95)..(54.82,22.59)..controls(54.11,19.24)and(53.53,16.1)..(53.25,14.48)..controls(52.97,12.85)and(52.98,12.75)..(52.36,14.45)--cycle;
\path[fill=pwSeq] (53.33,43.85)..controls(54.89,43.91)and(55.96,43.83)..(56.72,42.86)..controls(57.49,41.89)and(57.96,40.03)..(56.44,38.93)..controls(54.91,37.84)and(51.4,37.5)..(49.6,38.37)..controls(47.8,39.24)and(47.71,41.32)..(48.7,42.45)..controls(49.69,43.59)and(51.76,43.79)..(53.33,43.85)--cycle;
\path[fill=pwPencilFill] (74.62,22.15)..controls(74.39,19.84)and(74.95,17.25)..(75.45,15.64)..controls(75.94,14.04)and(76.37,13.42)..(77.64,13.32)..controls(78.92,13.23)and(81.04,13.65)..(81.86,14.89)..controls(82.67,16.12)and(82.18,18.17)..(82.31,19.51)..controls(82.44,20.85)and(83.2,21.48)..(85.16,22.31)..controls(87.12,23.13)and(90.28,24.15)..(91.73,24.76)..controls(93.18,25.37)and(92.92,25.57)..(90.16,26.11)..controls(87.4,26.66)and(82.16,27.56)..(79.02,27)..controls(75.88,26.45)and(74.85,24.45)..(74.62,22.15)--cycle;
\path[fill=pwLock] (45.73,39.8)..controls(41.19,45.96)and(42.55,48.37)..(44.03,49.1)..controls(45.52,49.83)and(47.14,48.89)..(47.72,47.58)..controls(48.3,46.27)and(47.84,44.6)..(45.99,40.19);
\path[fill=pwSeq] (36.8,20.98)..controls(40.33,19.72)and(44.58,18.19)..(47.1,17.36)..controls(49.61,16.53)and(50.39,16.41)..(51.37,15.16)..controls(52.35,13.92)and(53.55,11.55)..(49.13,11.47)..controls(44.72,11.38)and(34.69,13.59)..(30.18,16.1)..controls(25.67,18.61)and(26.66,21.42)..(28.56,22.33)..controls(30.46,23.24)and(33.27,22.24)..(36.8,20.98)--cycle;
\path[fill=pwPencilFill] (34.74,29.25)..controls(36.97,30.62)and(37.85,32.1)..(38.17,33.61)..controls(38.49,35.12)and(38.25,36.66)..(38.13,37.75)..controls(38,38.85)and(37.99,39.5)..(39.82,40.34)..controls(41.65,41.18)and(45.32,42.22)..(46.4,39.79)..controls(47.47,37.36)and(45.95,31.45)..(42,28.48)..controls(38.05,25.5)and(31.67,25.45)..(28.49,25.42)..controls(25.31,25.38)and(25.33,25.36)..(27.13,25.98)..controls(28.93,26.61)and(32.51,27.87)..(34.74,29.25)--cycle;
\path[fill=pwSeq] (80.82,39.82)..controls(83.71,38.54)and(86.19,36.95)..(88.29,35.45)..controls(90.4,33.95)and(92.13,32.53)..(92.04,31.23)..controls(91.95,29.93)and(90.04,28.75)..(87.84,29.01)..controls(85.65,29.27)and(83.17,30.98)..(80.05,32.28)..controls(76.94,33.59)and(73.2,34.48)..(71.64,36.2)..controls(70.09,37.92)and(70.72,40.46)..(72.68,41.25)..controls(74.65,42.05)and(77.94,41.09)..(80.82,39.82)--cycle;
\draw[ipeheavier] (24.77,25.1)..controls(28.77,9.1)and(88.77,9.1)..(92.77,25.1);
\draw[ipeheavier] (24.69,25.38)..controls(36.77,49.1)and(84.77,45.1)..(92.77,25.1);
\node[pwpole] at (24.99,25.28) {};
\node[pwpole] at (92.65,25.46) {};
\node[ipel] at (12.69,17.38) {$p_{1}$};
\node[ipel] at (95.81,29.53) {$p_{2}$};
\pwdisks{1.8}{38.1/37.88}
\node[ipel] at (39,29.94) {${\sf P}$};
\pwdisks{1.8}{45.87/40.39,57.24/41.71}
\node[ipel] at (49.08,46.13) {${\sf S}_1$};
\pwdisks{1.8}{52.79/13.57,67.78/40.86}
\node[ipel] at (61.08,22.84) {${\sf F}$};
\node[ipel] at (34.65,43.18) {${\sf H}$};
\node[ipel] at (27.05,9.47) {${\sf S}_{1}$};
\node[ipel] at (43.98,20.76) {${\sf L}$};
\node[ipel] at (82.7,38.69) {${\sf S}$};
\pwdisks{1.8}{62.97/13.37}
\node[ipel] at (76.61,18.02) {${\sf P}$};
\pwdisks{1.8}{76.08/14.81}
\node[ipel] at (80.19,4.47) {${\sf H}$};
\node[ipel] at (64.49,3.19) {${\sf S}$};
\pwdisks{1.8}{89.09/19.7}
\node[ipel] at (95.14,14.88) {${\sf D}_0$};
\pwdisks{1.8}{29.14/31.65,81.91/16.38}
\node[ipel] at (26.53,40.68) {${\sf S}$};
\node[ipel] at (89.51,5.6) {${\sf S}$};
\node[ipel] at (14.11,32.99) {${\sf D}_0$};}
\pwdeffig{IB13bii}{%
\useasboundingbox (0,0) rectangle (112.95,54.05);
\path[fill=pwSeq] (85.28,19.05)..controls(85.99,19.26)and(86.96,18.74)..(87.82,17.37)..controls(88.69,15.99)and(89.45,13.75)..(89.04,12.6)..controls(88.64,11.46)and(87.08,11.4)..(85.99,12.31)..controls(84.91,13.23)and(84.3,15.11)..(84.22,16.52)..controls(84.14,17.92)and(84.58,18.85)..(85.28,19.05)--cycle;
\path[fill=pwSeq] (32.12,40.26)..controls(32.89,40.76)and(33.5,40.93)..(34.13,39.6)..controls(34.75,38.27)and(35.39,35.44)..(34.93,33.99)..controls(34.47,32.55)and(32.9,32.49)..(31.82,33.4)..controls(30.73,34.32)and(30.13,36.2)..(30.28,37.56)..controls(30.44,38.92)and(31.36,39.75)..(32.12,40.26)--cycle;
\path[fill=pwDoorTrivial] (93.96,24.85)..controls(90.3,24.87)and(88.27,22.25)..(89.37,19.39)..controls(90.46,16.54)and(94.7,13.46)..(97.13,11.9)..controls(99.56,10.34)and(100.19,10.31)..(101.31,10.85)..controls(102.43,11.39)and(104.03,12.51)..(105.26,14.04)..controls(106.49,15.58)and(107.35,17.54)..(105.13,19.85)..controls(102.91,22.16)and(97.62,24.82)..(93.96,24.85)--cycle;
\path[fill=pwDoorTrivial] (17.33,40.61)..controls(15.13,38.06)and(13.96,33.66)..(15.38,30.79)..controls(16.79,27.92)and(20.79,26.59)..(22.79,25.92)..controls(24.79,25.26)and(24.79,25.26)..(25.94,25.36)..controls(27.08,25.46)and(29.37,25.66)..(29.57,28.88)..controls(29.77,32.09)and(27.88,38.31)..(25.32,41.08)..controls(22.76,43.84)and(19.53,43.16)..(17.33,40.61)--cycle;
\path[fill=pwSeq] (70.51,16.9)..controls(71.86,17.01)and(72.48,17.04)..(73.05,16.08)..controls(73.62,15.12)and(74.13,13.18)..(72.83,12.03)..controls(71.53,10.88)and(68.41,10.53)..(66.81,11.39)..controls(65.21,12.25)and(65.12,14.32)..(66.11,15.46)..controls(67.1,16.59)and(69.17,16.79)..(70.51,16.9)--cycle;
\path[fill=pwLock] (76.16,15.15)..controls(80.48,8.84)and(79.04,6.47)..(77.53,5.8)..controls(76.02,5.12)and(74.44,6.12)..(73.9,7.45)..controls(73.37,8.78)and(73.88,10.43)..(75.88,14.77);
\path[fill=pwPencilFill] (74.62,22.15)..controls(74.39,19.84)and(74.95,17.25)..(75.45,15.64)..controls(75.94,14.04)and(76.37,13.42)..(77.64,13.32)..controls(78.92,13.23)and(81.04,13.65)..(81.86,14.89)..controls(82.67,16.12)and(82.18,18.17)..(82.31,19.51)..controls(82.44,20.85)and(83.2,21.48)..(85.16,22.31)..controls(87.12,23.13)and(90.28,24.15)..(91.73,24.76)..controls(93.18,25.37)and(92.92,25.57)..(90.16,26.11)..controls(87.4,26.66)and(82.16,27.56)..(79.02,27)..controls(75.88,26.45)and(74.85,24.45)..(74.62,22.15)--cycle;
\path[fill=pwLock] (45.73,39.8)..controls(41.19,45.96)and(42.55,48.37)..(44.03,49.1)..controls(45.52,49.83)and(47.14,48.89)..(47.72,47.58)..controls(48.3,46.27)and(47.84,44.6)..(45.99,40.19);
\path[fill=pwSeq] (36.8,20.98)..controls(40.33,19.72)and(44.58,18.19)..(47.1,17.36)..controls(49.61,16.53)and(50.39,16.41)..(51.37,15.16)..controls(52.35,13.92)and(53.55,11.55)..(49.13,11.47)..controls(44.72,11.38)and(34.69,13.59)..(30.18,16.1)..controls(25.67,18.61)and(26.66,21.42)..(28.56,22.33)..controls(30.46,23.24)and(33.27,22.24)..(36.8,20.98)--cycle;
\path[fill=pwPencilFill] (34.74,29.25)..controls(36.97,30.62)and(37.85,32.1)..(38.17,33.61)..controls(38.49,35.12)and(38.25,36.66)..(38.13,37.75)..controls(38,38.85)and(37.99,39.5)..(39.82,40.34)..controls(41.65,41.18)and(45.32,42.22)..(46.4,39.79)..controls(47.47,37.36)and(45.95,31.45)..(42,28.48)..controls(38.05,25.5)and(31.67,25.45)..(28.49,25.42)..controls(25.31,25.38)and(25.33,25.36)..(27.13,25.98)..controls(28.93,26.61)and(32.51,27.87)..(34.74,29.25)--cycle;
\path[fill=pwSeq] (80.82,39.82)..controls(83.71,38.54)and(86.19,36.95)..(88.29,35.45)..controls(90.4,33.95)and(92.13,32.53)..(92.04,31.23)..controls(91.95,29.93)and(90.04,28.75)..(87.84,29.01)..controls(85.65,29.27)and(83.17,30.98)..(80.05,32.28)..controls(76.94,33.59)and(73.2,34.48)..(71.64,36.2)..controls(70.09,37.92)and(70.72,40.46)..(72.68,41.25)..controls(74.65,42.05)and(77.94,41.09)..(80.82,39.82)--cycle;
\path[fill=pwZone] plot[smooth cycle, tension=0.7] coordinates {(47.6,42.0) (53,43.6) (60,44.0) (66.3,43.4) (68.9,40.6) (67.9,33) (66.0,24) (64.6,16.5) (63.9,11.9) (59,10.5) (55,11.0) (53.6,14.5) (51.6,22) (49.6,31) (48.1,38.5)};
\path[fill=pwCrossFill] (52.13,14.53)..controls(51.28,16.31)and(49.55,19.97)..(48.81,23.83)..controls(48.07,27.68)and(48.31,31.73)..(48,34.55)..controls(47.69,37.38)and(46.83,38.98)..(46.38,39.82)..controls(45.94,40.67)and(45.91,40.75)..(45.93,40.84)..controls(45.95,40.93)and(46.02,41.02)..(47.2,39.64)..controls(48.38,38.27)and(50.67,35.43)..(51.79,32.7)..controls(52.9,29.97)and(52.85,27.35)..(52.85,24.08)..controls(52.85,20.81)and(52.9,16.89)..(52.93,14.87)..controls(52.97,12.85)and(52.98,12.75)..(52.13,14.53)--cycle;
\draw[ipeheavier] (24.77,25.1)..controls(28.77,9.1)and(88.77,9.1)..(92.77,25.1);
\draw[ipeheavier] (24.69,25.38)..controls(36.77,49.1)and(84.77,45.1)..(92.77,25.1);
\node[pwpole] at (24.99,25.28) {};
\node[pwpole] at (92.65,25.46) {};
\node[ipel] at (12.69,17.38) {$p_{1}$};
\node[ipel] at (95.81,29.53) {$p_{2}$};
\pwdisks{1.8}{38.1/37.88}
\node[ipel] at (39,29.94) {${\sf P}$};
\pwdisks{1.8}{45.87/40.39}
\pwdisks{1.8}{52.79/13.57,67.78/40.86}
\node[ipel] at (59.5,24.5) {${\sf F}$};
\node[ipel] at (34.65,43.18) {${\sf H}$};
\node[ipel] at (27.05,9.47) {${\sf S}_{1}$};
\node[ipel] at (43.98,20.76) {${\sf L}$};
\node[ipel] at (82.7,38.69) {${\sf S}$};
\pwdisks{1.8}{62.97/13.37}
\node[ipel] at (76.61,18.02) {${\sf P}$};
\pwdisks{1.8}{76.08/14.81}
\node[ipel] at (80.19,4.47) {${\sf H}$};
\node[ipel] at (64.49,3.19) {${\sf S}$};
\pwdisks{1.8}{89.09/19.7}
\node[ipel] at (95.14,14.88) {${\sf D}_0$};
\pwdisks{1.8}{29.14/31.65,81.91/16.38}
\node[ipel] at (26.53,40.68) {${\sf S}$};
\node[ipel] at (89.51,5.6) {${\sf S}$};
\node[ipel] at (14.11,32.99) {${\sf D}_0$};}
\pwdeffig{IB13biii}{%
\useasboundingbox (0,0) rectangle (112.95,53.26);
\path[fill=pwSeq] (86.82,20.41)..controls(87.66,19.94)and(88.74,18.59)..(89.04,17.45)..controls(89.34,16.31)and(88.86,15.39)..(87.93,15.36)..controls(86.99,15.33)and(85.61,16.2)..(85.02,17.13)..controls(84.42,18.06)and(84.61,19.06)..(85,19.76)..controls(85.39,20.47)and(85.98,20.88)..(86.82,20.41)--cycle;
\path[fill=pwSeq] (32.47,38.65)..controls(33.63,38.43)and(34.98,37.74)..(35.34,36.54)..controls(35.7,35.34)and(35.07,33.64)..(33.83,33)..controls(32.59,32.36)and(30.74,32.79)..(29.9,33.86)..controls(29.05,34.94)and(29.22,36.67)..(29.78,37.65)..controls(30.35,38.63)and(31.31,38.87)..(32.47,38.65)--cycle;
\path[fill=pwDoorTrivial] (93.9,25.41)..controls(90.44,25.82)and(88.82,23.97)..(89.92,21.12)..controls(91.02,18.26)and(94.84,14.41)..(97.06,12.46)..controls(99.29,10.52)and(99.92,10.49)..(101.04,11.03)..controls(102.15,11.57)and(103.76,12.69)..(104.99,14.22)..controls(106.22,15.76)and(107.07,17.72)..(104.86,20.03)..controls(102.64,22.34)and(97.35,25)..(93.9,25.41)--cycle;
\path[fill=pwDoorTrivial] (16.44,40.93)..controls(14.86,38.24)and(13.69,33.84)..(15.1,30.97)..controls(16.52,28.1)and(20.52,26.77)..(22.52,26.1)..controls(24.52,25.44)and(24.52,25.44)..(25.71,26.1)..controls(26.91,26.76)and(29.29,28.08)..(28.88,31.43)..controls(28.46,34.78)and(25.24,40.15)..(22.63,42.36)..controls(20.02,44.56)and(18.03,43.61)..(16.44,40.93)--cycle;
\path[fill=pwSeq] (82.56,38.9)..controls(85.27,37.86)and(88.41,35.58)..(89.97,33.2)..controls(91.53,30.82)and(91.53,28.35)..(89.23,28.12)..controls(86.94,27.89)and(82.36,29.9)..(79.65,32.18)..controls(76.94,34.45)and(76.09,36.99)..(76.82,38.36)..controls(77.55,39.73)and(79.84,39.94)..(82.56,38.9)--cycle;
\path[fill=pwPencilFill] (76.12,23.03)..controls(75.49,21.76)and(75.39,20.53)..(74.94,18.74)..controls(74.49,16.95)and(73.69,14.61)..(74.63,13.6)..controls(75.57,12.59)and(78.24,12.92)..(79.99,13.41)..controls(81.75,13.89)and(82.58,14.54)..(82.65,16.17)..controls(82.72,17.79)and(82.02,20.39)..(83.49,22.12)..controls(84.97,23.85)and(88.61,24.71)..(90.45,25.12)..controls(92.29,25.53)and(92.33,25.5)..(90.13,25.73)..controls(87.93,25.96)and(83.49,26.45)..(80.69,26.04)..controls(77.9,25.62)and(76.74,24.31)..(76.12,23.03)--cycle;
\path[fill=pwCrossFill] (52.13,14.53)..controls(51.28,16.31)and(49.55,19.97)..(48.81,23.83)..controls(48.07,27.68)and(48.31,31.73)..(48,34.55)..controls(47.69,37.38)and(46.83,38.98)..(46.38,39.82)..controls(45.94,40.67)and(45.91,40.75)..(45.93,40.84)..controls(45.95,40.93)and(46.02,41.02)..(47.2,39.64)..controls(48.38,38.27)and(50.67,35.43)..(51.79,32.7)..controls(52.9,29.97)and(52.85,27.35)..(52.85,24.08)..controls(52.84,20.81)and(52.9,16.89)..(52.93,14.87)..controls(52.97,12.85)and(52.98,12.75)..(52.13,14.53)--cycle;
\path[fill=pwZone] (54.82,23.47)..controls(54.75,19.75)and(54.14,16.83)..(53.69,15.35)..controls(53.24,13.88)and(52.95,13.86)..(53.07,13.3)..controls(53.2,12.75)and(53.74,11.65)..(54.8,11.14)..controls(55.86,10.62)and(57.43,10.68)..(60.47,10.91)..controls(63.51,11.13)and(68.02,11.51)..(70.59,12.06)..controls(73.16,12.6)and(73.79,13.3)..(74.06,13.57)..controls(74.33,13.84)and(74.24,13.67)..(73.63,15.77)..controls(73.03,17.87)and(71.91,22.24)..(71.72,26.65)..controls(71.52,31.05)and(72.25,35.48)..(72.74,37.7)..controls(73.22,39.91)and(73.47,39.91)..(72.93,40.41)..controls(72.38,40.91)and(71.04,41.92)..(68.77,42.53)..controls(66.5,43.15)and(63.31,43.37)..(59.69,43.4)..controls(56.07,43.43)and(52.03,43.25)..(49.76,42.81)..controls(47.5,42.37)and(47,41.65)..(46.78,41.25)..controls(46.57,40.85)and(46.63,40.76)..(47.87,39.98)..controls(49.12,39.19)and(51.53,37.7)..(52.98,34.7)..controls(54.42,31.7)and(54.9,27.18)..(54.82,23.47)--cycle;
\path[fill=pwLock] (45.73,39.8)..controls(41.19,45.96)and(42.55,48.37)..(44.03,49.1)..controls(45.52,49.83)and(47.14,48.89)..(47.72,47.58)..controls(48.3,46.27)and(47.84,44.6)..(45.99,40.19);
\path[fill=pwSeq] (36.8,20.98)..controls(40.33,19.72)and(44.58,18.19)..(47.1,17.36)..controls(49.61,16.53)and(50.39,16.41)..(51.37,15.16)..controls(52.35,13.92)and(53.54,11.55)..(49.13,11.47)..controls(44.72,11.38)and(34.69,13.59)..(30.18,16.1)..controls(25.67,18.61)and(26.66,21.42)..(28.56,22.33)..controls(30.46,23.24)and(33.27,22.24)..(36.8,20.98)--cycle;
\path[fill=pwPencilFill] (34.74,29.25)..controls(36.97,30.62)and(37.85,32.1)..(38.17,33.61)..controls(38.49,35.12)and(38.25,36.66)..(38.13,37.75)..controls(38,38.85)and(37.99,39.5)..(39.82,40.34)..controls(41.65,41.18)and(45.32,42.22)..(46.4,39.79)..controls(47.47,37.36)and(45.95,31.45)..(42,28.48)..controls(38.05,25.5)and(31.67,25.45)..(28.49,25.42)..controls(25.31,25.38)and(25.33,25.36)..(27.13,25.98)..controls(28.93,26.61)and(32.51,27.87)..(34.74,29.25)--cycle;
\draw[ipeheavier] (24.77,25.1)..controls(28.77,9.1)and(88.77,9.1)..(92.77,25.1);
\draw[ipeheavier] (24.69,25.38)..controls(36.77,49.1)and(84.77,45.1)..(92.77,25.1);
\node[pwpole] at (24.99,25.28) {};
\node[pwpole] at (92.65,25.46) {};
\node[ipel] at (12.69,17.38) {$p_{1}$};
\node[ipel] at (95.81,29.53) {$p_{2}$};
\pwdisks{1.8}{74.11/14.23,38.1/37.88}
\node[ipel] at (39,29.94) {${\sf P}$};
\pwdisks{1.8}{45.87/40.39,52.79/13.57}
\node[ipel] at (34.65,43.18) {${\sf H}$};
\pwdisks{1.8}{73.42/39.62}
\node[ipel] at (27.85,8.78) {${\sf S}_{1}$};
\node[ipel] at (42.75,20.61) {${\sf L}$};
\pwdisks{1.8}{82.38/16.59}
\node[ipel] at (76.53,18.11) {${\sf P}$};
\node[ipel] at (56.88,24.21) {${\sf F}^+$};
\node[ipel] at (87.4,36.17) {${\sf S}$};
\pwdisks{1.8}{28.51/31.28,89.94/20.78}
\node[ipel] at (26.47,39.6) {${\sf S}$};
\node[ipel] at (87.47,8.43) {${\sf S}$};
\node[ipel] at (14.65,31.65) {${\sf D}_0$};
\node[ipel] at (94.79,15.35) {${\sf D}_0$};}
\pwdeffig{IB13biv}{%
\useasboundingbox (0,0) rectangle (112.95,53.26);
\path[fill=pwSeq] (89.41,18.28)..controls(90.03,17.28)and(89.74,16.2)..(89.16,15.53)..controls(88.58,14.85)and(87.72,14.58)..(86.98,14.58)..controls(86.24,14.58)and(85.62,14.85)..(85.2,15.57)..controls(84.78,16.29)and(84.56,17.47)..(84.67,18.46)..controls(84.79,19.46)and(85.25,20.28)..(86.25,20.24)..controls(87.25,20.19)and(88.79,19.28)..(89.41,18.28)--cycle;
\path[fill=pwSeq] (34.76,36.55)..controls(35.59,35.65)and(35.58,34.35)..(35.04,33.52)..controls(34.51,32.7)and(33.45,32.34)..(32.31,32.47)..controls(31.16,32.6)and(29.94,33.21)..(29.32,33.95)..controls(28.7,34.68)and(28.68,35.55)..(28.98,36.31)..controls(29.29,37.08)and(29.92,37.76)..(31.08,37.85)..controls(32.24,37.94)and(33.92,37.44)..(34.76,36.55)--cycle;
\path[fill=pwDoorTrivial] (93.96,25.16)..controls(90.63,25.43)and(89.24,23.31)..(90.34,20.45)..controls(91.44,17.6)and(95.02,14.02)..(97.13,12.22)..controls(99.24,10.41)and(99.87,10.38)..(100.99,10.92)..controls(102.1,11.46)and(103.71,12.58)..(104.94,14.11)..controls(106.17,15.65)and(107.02,17.61)..(104.81,19.92)..controls(102.59,22.23)and(97.3,24.89)..(93.96,25.16)--cycle;
\path[fill=pwDoorTrivial] (17.18,40.17)..controls(15.67,37.62)and(14.07,33.47)..(15.27,30.73)..controls(16.47,27.99)and(20.47,26.66)..(22.47,25.99)..controls(24.47,25.33)and(24.47,25.33)..(25.59,25.97)..controls(26.71,26.62)and(28.94,27.91)..(28.46,31.13)..controls(27.97,34.35)and(24.75,39.5)..(22.44,41.6)..controls(20.12,43.69)and(18.7,42.72)..(17.18,40.17)--cycle;
\path[fill=pwSeq] (81.04,39.91)..controls(85.27,37.86)and(88.41,35.58)..(89.97,33.2)..controls(91.53,30.82)and(91.53,28.35)..(88.81,28.98)..controls(86.09,29.6)and(80.67,33.31)..(75.8,35.35)..controls(70.93,37.39)and(66.62,37.76)..(65.1,39.19)..controls(63.58,40.62)and(64.86,43.1)..(68.16,43.44)..controls(71.47,43.78)and(76.8,41.96)..(81.04,39.91)--cycle;
\path[fill=pwPencilFill] (56.34,16.18)..controls(52.85,13.59)and(52.97,13.83)..(52.99,13.31)..controls(53,12.8)and(52.92,11.53)..(55.47,11.1)..controls(58.02,10.68)and(63.21,11.09)..(67.93,11.62)..controls(72.65,12.15)and(76.91,12.8)..(79.41,13.41)..controls(81.91,14.02)and(82.66,14.61)..(82.69,16.2)..controls(82.72,17.79)and(82.02,20.39)..(83.49,22.12)..controls(84.97,23.85)and(88.61,24.71)..(90.45,25.12)..controls(92.29,25.53)and(92.33,25.5)..(89.29,26.17)..controls(86.25,26.85)and(80.12,28.22)..(73.52,26.2)..controls(66.91,24.18)and(59.82,18.77)..(56.34,16.18)--cycle;
\path[fill=pwCrossFill] (52.55,14.65)..controls(52.11,16.55)and(51.23,20.46)..(51.53,23.81)..controls(51.83,27.16)and(53.32,29.96)..(55.1,32.76)..controls(56.88,35.56)and(58.95,38.35)..(60.08,39.74)..controls(61.21,41.13)and(61.41,41.11)..(61.49,41.15)..controls(61.56,41.19)and(61.53,41.29)..(61.51,40.22)..controls(61.5,39.16)and(61.51,36.92)..(60.67,33.76)..controls(59.83,30.61)and(58.13,26.52)..(56.7,22.9)..controls(55.27,19.28)and(54.11,16.12)..(53.54,14.49)..controls(52.97,12.85)and(52.98,12.75)..(52.55,14.65)--cycle;
\path[fill=pwSeq] (36.8,20.98)..controls(40.33,19.72)and(44.58,18.19)..(47.1,17.36)..controls(49.61,16.53)and(50.39,16.41)..(51.37,15.16)..controls(52.35,13.92)and(53.55,11.55)..(49.13,11.47)..controls(44.71,11.38)and(34.69,13.59)..(30.18,16.1)..controls(25.67,18.61)and(26.66,21.42)..(28.56,22.33)..controls(30.46,23.24)and(33.27,22.24)..(36.8,20.98)--cycle;
\path[fill=pwPencilFill] (34.74,29.25)..controls(36.97,30.62)and(37.85,32.1)..(38.17,33.61)..controls(38.49,35.12)and(38.25,36.66)..(38.13,37.75)..controls(38,38.85)and(37.99,39.5)..(40.55,40.44)..controls(43.11,41.39)and(48.25,42.63)..(52.12,43.13)..controls(55.99,43.64)and(58.6,43.39)..(59.88,43.03)..controls(61.15,42.66)and(61.1,42.16)..(58.13,39.12)..controls(55.16,36.07)and(49.27,30.47)..(43.32,27.75)..controls(37.36,25.04)and(31.32,25.22)..(28.32,25.3)..controls(25.31,25.38)and(25.33,25.36)..(27.13,25.98)..controls(28.93,26.61)and(32.51,27.87)..(34.74,29.25)--cycle;
\draw[ipeheavier] (24.77,25.1)..controls(28.77,9.1)and(88.77,9.1)..(92.77,25.1);
\draw[ipeheavier] (24.69,25.38)..controls(36.77,49.1)and(84.77,45.1)..(92.77,25.1);
\node[pwpole] at (24.99,25.28) {};
\node[pwpole] at (92.65,25.46) {};
\node[ipel] at (12.69,17.38) {$p_{1}$};
\node[ipel] at (95.81,29.53) {$p_{2}$};
\pwdisks{1.8}{38.1/37.88,52.79/13.57}
\node[ipel] at (27.85,8.78) {${\sf S}_{1}$};
\pwdisks{1.8}{82.38/16.59}
\node[ipel] at (87.4,36.17) {${\sf S}$};
\node[ipel] at (61.08,25.21) {${\sf L}$};
\path[fill=pwLock] (61.27,42.11)..controls(56.73,48.27)and(58.08,50.68)..(59.57,51.41)..controls(61.05,52.14)and(62.67,51.19)..(63.25,49.88)..controls(63.83,48.57)and(63.38,46.9)..(61.53,42.5);
\pwdisks{1.8}{61.14/41.45}
\node[ipel] at (41.31,31) {${\sf P}$};
\node[ipel] at (70.44,17.14) {${\sf P}$};
\node[ipel] at (64.29,45.22) {${\sf H}$};
\pwdisks{1.8}{28.32/31.06,90.39/20.86}
\node[ipel] at (86.72,6.77) {${\sf S}$};
\node[ipel] at (27.23,38.34) {${\sf S}$};
\node[ipel] at (14.29,32.79) {${\sf D}_0$};
\node[ipel] at (94.17,14.91) {${\sf D}_0$};}
\pwdeffig{IB21a}{%
\useasboundingbox (0,0) rectangle (112.85,55.27);
\path[fill=pwDoor] (18.57,41.17)..controls(15.88,38.09)and(14.71,33.69)..(16.12,30.82)..controls(17.54,27.95)and(21.54,26.62)..(23.54,25.95)..controls(25.54,25.28)and(25.54,25.28)..(27.3,26.24)..controls(29.07,27.2)and(32.6,29.11)..(33.3,32.86)..controls(33.99,36.6)and(31.85,42.17)..(28.67,44.08)..controls(25.49,46)and(21.27,44.25)..(18.57,41.17)--cycle;
\path[fill=pwSeq] (40.87,44.22)..controls(43.64,45.11)and(46.41,45.42)..(48.46,44.65)..controls(50.51,43.88)and(51.85,42.04)..(50.09,39.83)..controls(48.34,37.63)and(43.49,35.07)..(40.05,35.1)..controls(36.62,35.14)and(34.6,37.76)..(34.97,39.81)..controls(35.35,41.86)and(38.11,43.33)..(40.87,44.22)--cycle;
\path[fill=pwZone] (52.41,38.79)..controls(52.94,35.98)and(53.91,30.37)..(53.35,26.27)..controls(52.79,22.16)and(50.69,19.56)..(49.34,17.67)..controls(47.98,15.78)and(47.36,14.61)..(46.98,14.04)..controls(46.59,13.46)and(46.42,13.48)..(46.81,12.84)..controls(47.2,12.19)and(48.14,10.88)..(51.29,10.49)..controls(54.43,10.1)and(59.78,10.62)..(63.84,10.87)..controls(67.9,11.12)and(70.67,11.11)..(72.25,11.43)..controls(73.83,11.76)and(74.22,12.42)..(74.67,14.78)..controls(75.12,17.13)and(75.62,21.18)..(75.87,24.88)..controls(76.11,28.59)and(76.08,31.96)..(75.74,34.42)..controls(75.39,36.88)and(74.72,38.42)..(74.36,39.32)..controls(73.99,40.22)and(73.93,40.47)..(73.95,40.91)..controls(73.96,41.35)and(74.05,41.99)..(70.65,42.66)..controls(67.25,43.32)and(60.36,44.02)..(56.63,43.86)..controls(52.89,43.69)and(52.31,42.66)..(52.06,42.14)..controls(51.81,41.62)and(51.88,41.6)..(52.41,38.79)--cycle;
\path[fill=pwSeq] (35.02,21.77)..controls(36.78,21.05)and(37.48,20.6)..(39.19,19.75)..controls(40.91,18.9)and(43.64,17.65)..(45.11,15.9)..controls(46.57,14.15)and(46.76,11.89)..(43.15,11.84)..controls(39.53,11.78)and(32.1,13.91)..(28.88,16.39)..controls(25.66,18.86)and(26.65,21.67)..(28.55,22.58)..controls(30.45,23.49)and(33.27,22.5)..(35.02,21.77)--cycle;
\path[fill=pwCrossFill] (45.84,15.48)..controls(45.05,17.02)and(43.43,20.18)..(42.66,23.03)..controls(41.88,25.88)and(41.95,28.43)..(43.76,31.39)..controls(45.57,34.35)and(49.12,37.72)..(50.86,39.45)..controls(52.61,41.18)and(52.54,41.26)..(52.44,41.28)..controls(52.34,41.31)and(52.2,41.27)..(51.85,39.34)..controls(51.49,37.42)and(50.91,33.6)..(50.36,30.39)..controls(49.81,27.18)and(49.3,24.58)..(48.67,21.96)..controls(48.05,19.34)and(47.32,16.71)..(46.97,15.36)..controls(46.61,14.01)and(46.64,13.94)..(45.84,15.48)--cycle;
\path[fill=pwSeq] (82.06,20.3)..controls(84.33,21.31)and(87.01,22.72)..(89.12,22.34)..controls(91.23,21.96)and(92.76,19.8)..(91.52,17.52)..controls(90.28,15.23)and(86.26,12.83)..(83.23,12.9)..controls(80.19,12.97)and(78.15,15.52)..(78.05,17.1)..controls(77.95,18.68)and(79.8,19.29)..(82.06,20.3)--cycle;
\path[fill=pwSeq] (84.28,38.96)..controls(87.01,37.38)and(90.93,34.24)..(91.66,31.86)..controls(92.39,29.48)and(89.93,27.86)..(87.09,28.5)..controls(84.25,29.13)and(81.04,32.02)..(79.54,34.42)..controls(78.04,36.81)and(78.26,38.71)..(79.13,39.64)..controls(80.01,40.57)and(81.54,40.54)..(84.28,38.96)--cycle;
\draw[ipeheavier] (24.65,25.1)..controls(28.65,9.1)and(88.65,9.1)..(92.65,25.1);
\draw[ipeheavier] (24.57,25.38)..controls(36.65,49.1)and(84.65,45.1)..(92.65,25.1);
\node[pwpole] at (24.87,25.28) {};
\node[pwpole] at (92.53,25.46) {};
\node[ipel] at (12.57,17.38) {$p_{1}$};
\node[ipel] at (95.69,29.53) {$p_{2}$};
\pwdisks{1.8}{73.99/14.23,74.46/39.33}
\node[ipel] at (25.02,9.74) {${\sf S}_1$};
\node[ipel] at (56.27,24.3) {${\sf F}$};
\node[ipel] at (83.72,38.76) {${\sf S}$};
\node[ipel] at (86.63,10.48) {${\sf S}$};
\node[ipel] at (36.01,23.57) {${\sf L}$};
\pwdisks{1.8}{51.76/41.08}
\node[ipel] at (33.71,47.34) {${\sf S}_1$};
\pwdisks{1.8}{33.45/35.34,46.64/13.73}
\node[ipel] at (18.76,32.33) {${\sf D}^*$};}
\pwdeffig{IB21bi}{%
\useasboundingbox (0,0) rectangle (112.85,50.53);
\path[fill=pwLateral] (29.96,28.19)..controls(28.48,26.52)and(26.77,25.71)..(25.87,25.27)..controls(24.98,24.83)and(24.89,24.76)..(24.83,26.25)..controls(24.76,27.75)and(24.72,30.8)..(26.15,32.58)..controls(27.58,34.35)and(30.48,34.85)..(32.03,35.03)..controls(33.58,35.21)and(33.77,35.06)..(33.24,33.73)..controls(32.7,32.39)and(31.44,29.87)..(29.96,28.19)--cycle;
\path[fill=pwLock] (33.18,35.84)..controls(28.64,42)and(29.99,44.41)..(31.48,45.14)..controls(32.96,45.87)and(34.58,44.92)..(35.16,43.61)..controls(35.74,42.3)and(35.29,40.63)..(33.44,36.23);
\path[fill=pwZone] (36.45,34.86)..controls(39.57,33.28)and(45.61,31.01)..(48.13,27.9)..controls(50.64,24.8)and(49.61,20.88)..(48.8,18.33)..controls(47.98,15.78)and(47.36,14.61)..(46.98,14.04)..controls(46.59,13.46)and(46.42,13.48)..(46.81,12.84)..controls(47.2,12.19)and(48.14,10.88)..(51.29,10.49)..controls(54.43,10.1)and(59.78,10.62)..(63.84,10.87)..controls(67.9,11.12)and(70.67,11.11)..(72.25,11.43)..controls(73.83,11.76)and(74.22,12.42)..(74.67,14.78)..controls(75.12,17.13)and(75.62,21.18)..(75.87,24.88)..controls(76.11,28.59)and(76.08,31.96)..(75.74,34.42)..controls(75.39,36.88)and(74.72,38.42)..(74.36,39.32)..controls(73.99,40.22)and(73.93,40.47)..(73.24,41.03)..controls(72.55,41.6)and(71.24,42.48)..(67.48,43.03)..controls(63.72,43.58)and(57.53,43.8)..(51.36,42.94)..controls(45.2,42.08)and(39.07,40.13)..(36.1,38.72)..controls(33.14,37.32)and(33.33,36.44)..(36.45,34.86)--cycle;
\path[fill=pwSeq] (35.02,21.77)..controls(36.78,21.05)and(37.48,20.6)..(39.19,19.75)..controls(40.91,18.9)and(43.64,17.65)..(45.11,15.9)..controls(46.57,14.15)and(46.76,11.89)..(43.15,11.84)..controls(39.53,11.78)and(32.1,13.91)..(28.88,16.39)..controls(25.66,18.86)and(26.65,21.67)..(28.55,22.58)..controls(30.45,23.49)and(33.27,22.5)..(35.02,21.77)--cycle;
\path[fill=pwCrossFill] (46.22,15.34)..controls(45.8,16.74)and(44.94,19.62)..(43.72,21.83)..controls(42.5,24.04)and(40.93,25.58)..(39.13,27.68)..controls(37.33,29.78)and(35.31,32.44)..(34.32,33.81)..controls(33.34,35.17)and(33.39,35.25)..(33.42,35.3)..controls(33.44,35.35)and(33.44,35.38)..(33.48,35.19)..controls(33.52,34.99)and(33.59,34.58)..(36.39,33.19)..controls(39.2,31.8)and(44.73,29.44)..(46.88,26.09)..controls(49.04,22.75)and(47.81,18.42)..(47.21,16.21)..controls(46.61,14.01)and(46.64,13.94)..(46.22,15.34)--cycle;
\path[fill=pwSeq] (82.06,20.3)..controls(84.33,21.31)and(87.01,22.72)..(89.12,22.34)..controls(91.23,21.96)and(92.76,19.8)..(91.52,17.52)..controls(90.28,15.23)and(86.26,12.83)..(83.23,12.9)..controls(80.19,12.97)and(78.15,15.52)..(78.05,17.1)..controls(77.95,18.68)and(79.8,19.29)..(82.06,20.3)--cycle;
\path[fill=pwSeq] (84.28,38.96)..controls(87.01,37.38)and(90.93,34.24)..(91.66,31.86)..controls(92.39,29.48)and(89.93,27.86)..(87.09,28.5)..controls(84.25,29.13)and(81.04,32.02)..(79.54,34.42)..controls(78.04,36.81)and(78.26,38.71)..(79.13,39.64)..controls(80.01,40.57)and(81.54,40.54)..(84.28,38.96)--cycle;
\draw[ipeheavier] (24.65,25.1)..controls(28.65,9.1)and(88.65,9.1)..(92.65,25.1);
\draw[ipeheavier] (24.57,25.38)..controls(36.65,49.1)and(84.65,45.1)..(92.65,25.1);
\node[pwpole] at (92.53,25.46) {};
\node[ipel] at (12.57,17.38) {$p_{1}$};
\node[ipel] at (95.69,29.53) {$p_{2}$};
\pwdisks{1.8}{73.99/14.23,74.46/39.33}
\node[ipel] at (25.02,9.74) {${\sf S}_1$};
\node[ipel] at (56.27,24.3) {${\sf F}$};
\node[ipel] at (83.72,38.76) {${\sf S}$};
\node[ipel] at (86.63,10.48) {${\sf S}$};
\pwdisks{1.8}{46.64/13.73}
\node[ipel] at (33.46,22.91) {${\sf L}$};
\pwdisks{1.8}{33.45/35.34}
\node[pwpole] at (24.87,25.28) {};
\node[ipel] at (18.76,31.35) {${\sf L}^*$};
\node[ipel] at (36.22,42.61) {${\sf H}$};
\pwdisks{1.8}{28.34/30.92}}
\pwdeffig{IB21bii}{%
\useasboundingbox (0,0) rectangle (112.85,55.65);
\path[fill=pwZone] (36.45,34.86)..controls(39.57,33.28)and(45.61,31.01)..(48.13,27.9)..controls(50.64,24.8)and(49.61,20.88)..(48.8,18.33)..controls(47.98,15.78)and(47.36,14.61)..(46.98,14.04)..controls(46.59,13.46)and(46.42,13.48)..(46.81,12.84)..controls(47.2,12.19)and(48.14,10.88)..(51.29,10.49)..controls(54.43,10.1)and(59.78,10.62)..(63.84,10.87)..controls(67.9,11.12)and(70.67,11.11)..(72.25,11.43)..controls(73.83,11.76)and(74.22,12.42)..(74.67,14.78)..controls(75.12,17.13)and(75.62,21.18)..(75.87,24.88)..controls(76.11,28.59)and(76.08,31.96)..(75.74,34.42)..controls(75.39,36.88)and(74.72,38.42)..(74.36,39.32)..controls(73.99,40.22)and(73.93,40.47)..(73.24,41.03)..controls(72.55,41.6)and(71.24,42.48)..(67.48,43.03)..controls(63.72,43.58)and(57.53,43.8)..(51.36,42.94)..controls(45.2,42.08)and(39.07,40.13)..(36.1,38.72)..controls(33.14,37.32)and(33.33,36.44)..(36.45,34.86)--cycle;
\path[fill=pwSeq] (35.02,21.77)..controls(36.78,21.05)and(37.48,20.6)..(39.19,19.75)..controls(40.91,18.9)and(43.64,17.65)..(45.11,15.9)..controls(46.57,14.15)and(46.76,11.89)..(43.15,11.84)..controls(39.53,11.78)and(32.1,13.91)..(28.88,16.39)..controls(25.66,18.86)and(26.65,21.67)..(28.55,22.58)..controls(30.45,23.49)and(33.27,22.5)..(35.02,21.77)--cycle;
\path[fill=pwCrossFill] (46.22,15.34)..controls(45.8,16.74)and(44.94,19.62)..(43.72,21.83)..controls(42.5,24.04)and(40.93,25.58)..(39.13,27.68)..controls(37.33,29.78)and(35.31,32.44)..(34.32,33.81)..controls(33.34,35.17)and(33.39,35.25)..(33.42,35.3)..controls(33.44,35.35)and(33.44,35.38)..(33.48,35.19)..controls(33.52,34.99)and(33.59,34.58)..(36.39,33.19)..controls(39.2,31.8)and(44.73,29.44)..(46.88,26.09)..controls(49.04,22.75)and(47.81,18.42)..(47.21,16.21)..controls(46.61,14.01)and(46.64,13.94)..(46.22,15.34)--cycle;
\path[fill=pwSeq] (82.06,20.3)..controls(84.33,21.31)and(87.01,22.72)..(89.12,22.34)..controls(91.23,21.96)and(92.76,19.8)..(91.52,17.52)..controls(90.28,15.23)and(86.26,12.83)..(83.23,12.9)..controls(80.19,12.97)and(78.15,15.52)..(78.05,17.1)..controls(77.95,18.68)and(79.8,19.29)..(82.06,20.3)--cycle;
\path[fill=pwSeq] (84.28,38.96)..controls(87.01,37.38)and(90.93,34.24)..(91.66,31.86)..controls(92.39,29.48)and(89.93,27.86)..(87.09,28.5)..controls(84.25,29.13)and(81.04,32.02)..(79.54,34.42)..controls(78.04,36.81)and(78.26,38.71)..(79.13,39.64)..controls(80.01,40.57)and(81.54,40.54)..(84.28,38.96)--cycle;
\draw[ipeheavier] (24.65,25.1)..controls(28.65,9.1)and(88.65,9.1)..(92.65,25.1);
\draw[ipeheavier] (24.57,25.38)..controls(36.65,49.1)and(84.65,45.1)..(92.65,25.1);
\node[pwpole] at (92.53,25.46) {};
\node[ipel] at (12.57,17.38) {$p_{1}$};
\node[ipel] at (95.69,29.53) {$p_{2}$};
\pwdisks{1.8}{73.99/14.23,74.46/39.33}
\node[ipel] at (25.02,9.74) {${\sf S}_1$};
\node[ipel] at (56.27,24.3) {${\sf F}_1$};
\node[ipel] at (83.72,38.76) {${\sf S}$};
\node[ipel] at (86.63,10.48) {${\sf S}$};
\pwdisks{1.8}{46.64/13.73}
\node[ipel] at (33.46,22.91) {${\sf L}$};
\node[ipel] at (18.76,31.35) {${\sf L}$};
\path[fill=pwCat] (33.19,34.64)--(29.41,47.31)--(33.14,54.51)--(37.55,47.19)--cycle;
\node[ipel] at (38.79,47.73) {${\sf R}_2$};
\path[fill=pwLateral] (29.96,28.19)..controls(28.48,26.52)and(26.77,25.71)..(25.87,25.27)..controls(24.98,24.83)and(24.89,24.76)..(24.83,26.25)..controls(24.76,27.75)and(24.72,30.8)..(26.15,32.58)..controls(27.58,34.35)and(30.48,34.85)..(32.03,35.03)..controls(33.58,35.21)and(33.77,35.06)..(33.24,33.73)..controls(32.7,32.39)and(31.44,29.87)..(29.96,28.19)--cycle;
\pwdisks{1.8}{33.32/34.89}
\node[pwpole] at (24.87,25.28) {};}
\pwdeffig{IB21biii}{%
\useasboundingbox (0,0) rectangle (232.4,65.1);
\path[fill=pwSeq] (146.61,24.55)..controls(148.36,23.83)and(149.06,23.37)..(151.86,22.67)..controls(154.65,21.97)and(159.53,21.02)..(161.1,18.95)..controls(162.67,16.88)and(160.92,13.69)..(156.23,13.48)..controls(151.54,13.27)and(143.89,16.05)..(140.57,18.84)..controls(137.24,21.63)and(138.24,24.44)..(140.14,25.35)..controls(142.04,26.26)and(144.85,25.27)..(146.61,24.55)--cycle;
\path[fill=pwLateral] (38.91,37.39)..controls(33.33,34.58)and(28.97,31.31)..(26.75,29.65)..controls(24.53,27.98)and(24.44,27.91)..(24.88,30.7)..controls(25.32,33.48)and(26.29,39.11)..(31.9,41.95)..controls(37.51,44.78)and(47.77,44.82)..(52.91,44.85)..controls(58.05,44.88)and(58.09,44.9)..(54.7,43.73)..controls(51.31,42.56)and(44.5,40.2)..(38.91,37.39)--cycle;
\path[fill=pwCat] (58.17,45.02)--(54.39,57.69)--(58.12,64.9)--(62.53,57.57)--cycle;
\path[fill=pwZone] plot[smooth cycle, tension=0.6] coordinates {(56.74,33.66) (51.2,23.5) (50.3,15.2) (56,12.6) (66,12.4) (75,13.9) (81.8,16.9) (81.4,20.6) (76.5,23.2) (68.5,29.92) (61.6,39.6) (58.1,44.2)};
\path[fill=pwSeq] plot[smooth cycle, tension=0.6] coordinates {(79.2,17.4) (86.2,19.3) (91.3,23.6) (93.2,27.4) (91.2,28.4) (87.6,25.2) (82.6,22.3) (79.0,21.0)};
\pwdisks{1.8}{80.45/19.26}
\node[ipel] at (90.6,15.2) {${\sf S}$};
\path[fill=pwCrossFill] plot[smooth cycle, tension=0.6] coordinates {(49.85,16.92) (51.4,21.5) (54.3,30.5) (57.1,40) (58,44.69) (54.9,40.2) (50.8,32) (48.7,24) (48.9,18.6)};
\path[fill=pwSeq] (34.57,24.93)..controls(36.33,24.21)and(37.03,23.75)..(39.82,23.05)..controls(42.61,22.35)and(47.5,21.4)..(49.07,19.33)..controls(50.63,17.25)and(48.89,14.07)..(44.19,13.86)..controls(39.5,13.65)and(31.86,16.43)..(28.53,19.22)..controls(25.21,22.01)and(26.2,24.82)..(28.1,25.73)..controls(30,26.64)and(32.81,25.65)..(34.57,24.93)--cycle;
\path[fill=pwSeq] (81.06,43.12)..controls(86.55,40.53)and(90.48,37.39)..(91.21,35.01)..controls(91.94,32.63)and(89.48,31.01)..(86.61,31.53)..controls(83.73,32.04)and(80.45,34.68)..(76.26,36.45)..controls(72.08,38.21)and(66.99,39.09)..(64.37,41.17)..controls(61.75,43.24)and(61.6,46.51)..(65.06,47.13)..controls(68.51,47.75)and(75.57,45.71)..(81.06,43.12)--cycle;
\draw[ipeheavier] (24.2,28.26)..controls(28.2,12.26)and(88.2,12.26)..(92.2,28.26);
\draw[ipeheavier] (24.12,28.54)..controls(36.2,52.26)and(84.2,48.26)..(92.2,28.26);
\node[pwpole] at (92.07,28.62) {};
\node[ipel] at (12.12,20.54) {$p_{1}$};
\node[ipel] at (95.23,32.68) {$p_{2}$};
\node[ipel] at (24.57,12.9) {${\sf S}_1$};
\node[ipel] at (45.2,31.5) {${\sf L}$};
\node[ipel] at (18.31,34.5) {${\sf L}$};
\node[pwpole] at (24.42,28.43) {};
\pwdisks{1.8}{49.85/16.92,58/44.69}
\node[ipel] at (66.22,55.99) {${\sf R}_2$};
\node[ipel] at (79.7,46.07) {${\sf S}_2$};
\pwdisks{1.8}{72.1/42.85,83.37/38.16}
\path[fill=pwLateral] (150.91,37.39)..controls(145.33,34.58)and(140.97,31.31)..(138.75,29.65)..controls(136.53,27.98)and(136.44,27.91)..(136.88,30.7)..controls(137.32,33.48)and(138.29,39.11)..(143.9,41.95)..controls(149.51,44.78)and(159.77,44.82)..(164.91,44.85)..controls(170.06,44.88)and(170.09,44.9)..(166.7,43.73)..controls(163.31,42.56)and(156.5,40.2)..(150.91,37.39)--cycle;
\path[fill=pwCat] (170.17,45.02)--(166.39,57.69)--(170.12,64.9)--(174.53,57.57)--cycle;
\path[fill=pwZone] plot[smooth cycle, tension=0.6] coordinates {(168.74,33.66) (163.2,23.5) (162.3,15.2) (168,12.6) (178,12.4) (187,13.9) (193.8,16.9) (193.4,20.6) (188.5,23.2) (180.5,29.92) (173.6,39.6) (170.1,44.2)};
\path[fill=pwSeq] plot[smooth cycle, tension=0.6] coordinates {(191.2,17.4) (198.2,19.3) (203.3,23.6) (205.2,27.4) (203.2,28.4) (199.6,25.2) (194.6,22.3) (191.0,21.0)};
\pwdisks{1.8}{192.45/19.26}
\node[ipel] at (202.6,15.2) {${\sf S}$};
\path[fill=pwCrossFill] plot[smooth cycle, tension=0.6] coordinates {(161.85,16.92) (163.4,21.5) (166.3,30.5) (169.1,40) (170,44.69) (166.9,40.2) (162.8,32) (160.7,24) (160.9,18.6)};
\draw[ipeheavier] (136.2,28.26)..controls(140.2,12.26)and(200.2,12.26)..(204.2,28.26);
\draw[ipeheavier] (136.12,28.54)..controls(148.2,52.26)and(196.2,48.26)..(204.2,28.26);
\node[pwpole] at (204.07,28.62) {};
\node[ipel] at (124.12,20.54) {$p_{1}$};
\node[ipel] at (207.23,32.68) {$p_{2}$};
\node[ipel] at (157.2,31.5) {${\sf L}$};
\node[ipel] at (130.31,34.5) {${\sf L}$};
\node[pwpole] at (136.42,28.43) {};
\pwdisks{1.8}{161.85/16.92,170/44.69}
\node[ipel] at (178.22,55.99) {${\sf R}_2$};
\node[ipel] at (134.13,9.08) {${\sf S}_1$};
\path[fill=pwLock] (193.12,39.3)..controls(188.58,45.47)and(188.51,50.43)..(190.06,52.62)..controls(191.61,54.8)and(194.79,54.19)..(195.69,51.52)..controls(196.6,48.85)and(195.23,44.1)..(193.38,39.7);
\pwdisks{1.8}{193.04/39.44}
\node[ipel] at (198.77,49.39) {${\sf H}_{1}$};
\node[ipel] at (63.36,4.89) {${\sf seq}({\sf SLH})$};
\node[ipel] at (179.13,4.73) {${\sf seq}({\sf SLH})$};}
\pwdeffig{IB21c}{%
\useasboundingbox (0,0) rectangle (112.85,55.27);
\path[fill=pwDoor] (86.29,37)..controls(84.13,34.58)and(83.97,33.81)..(85.33,32.07)..controls(86.69,30.33)and(89.58,27.61)..(91.38,26.8)..controls(93.18,26)and(93.89,27.12)..(96.23,28.38)..controls(98.58,29.64)and(102.55,31.04)..(102.91,34.26)..controls(103.27,37.49)and(100.02,42.53)..(96.32,43.01)..controls(92.61,43.49)and(88.45,39.42)..(86.29,37)--cycle;
\path[fill=pwSeq] (77.05,41.98)..controls(79.25,41.26)and(82.11,39.84)..(83.06,38.01)..controls(84.01,36.18)and(83.05,33.94)..(80.74,33.71)..controls(78.44,33.49)and(74.78,35.28)..(73.07,37.13)..controls(71.35,38.97)and(71.57,40.87)..(72.44,41.8)..controls(73.32,42.73)and(74.86,42.7)..(77.05,41.98)--cycle;
\path[fill=pwDoor] (18.57,41.17)..controls(15.88,38.09)and(14.71,33.69)..(16.12,30.82)..controls(17.54,27.95)and(21.54,26.62)..(23.54,25.95)..controls(25.54,25.28)and(25.54,25.28)..(27.3,26.24)..controls(29.07,27.2)and(32.6,29.11)..(33.3,32.86)..controls(33.99,36.6)and(31.85,42.17)..(28.67,44.08)..controls(25.49,46)and(21.27,44.25)..(18.57,41.17)--cycle;
\path[fill=pwSeq] (40.87,44.22)..controls(43.64,45.11)and(46.41,45.42)..(48.46,44.65)..controls(50.51,43.88)and(51.85,42.04)..(50.09,39.83)..controls(48.34,37.63)and(43.49,35.07)..(40.05,35.1)..controls(36.62,35.14)and(34.6,37.76)..(34.97,39.81)..controls(35.35,41.86)and(38.11,43.33)..(40.87,44.22)--cycle;
\path[fill=pwZone] (52.41,38.79)..controls(52.94,35.98)and(53.91,30.37)..(53.35,26.27)..controls(52.79,22.16)and(50.69,19.56)..(49.34,17.67)..controls(47.98,15.78)and(47.36,14.61)..(46.98,14.04)..controls(46.59,13.46)and(46.42,13.48)..(46.81,12.84)..controls(47.2,12.19)and(48.14,10.88)..(51.29,10.49)..controls(54.43,10.1)and(59.78,10.62)..(63.84,10.87)..controls(67.9,11.12)and(70.67,11.11)..(72.25,11.43)..controls(73.83,11.76)and(74.22,12.42)..(73.51,15.32)..controls(72.79,18.22)and(70.98,23.35)..(70.12,27.53)..controls(69.27,31.72)and(69.37,34.97)..(69.47,37.21)..controls(69.57,39.44)and(69.68,40.68)..(69.6,41.49)..controls(69.52,42.3)and(69.26,42.7)..(68.15,43.06)..controls(67.03,43.41)and(65.05,43.72)..(62.47,43.99)..controls(59.88,44.26)and(56.68,44.49)..(54.79,44.09)..controls(52.89,43.69)and(52.31,42.66)..(52.06,42.14)..controls(51.81,41.62)and(51.88,41.6)..(52.41,38.79)--cycle;
\path[fill=pwSeq] (35.02,21.77)..controls(36.78,21.05)and(37.48,20.6)..(39.19,19.75)..controls(40.91,18.9)and(43.64,17.65)..(45.11,15.9)..controls(46.57,14.15)and(46.76,11.89)..(43.15,11.84)..controls(39.53,11.78)and(32.1,13.91)..(28.88,16.39)..controls(25.66,18.86)and(26.65,21.67)..(28.55,22.58)..controls(30.45,23.49)and(33.27,22.5)..(35.02,21.77)--cycle;
\path[fill=pwCrossFill] (45.84,15.48)..controls(45.05,17.02)and(43.43,20.18)..(42.66,23.03)..controls(41.88,25.88)and(41.95,28.43)..(43.76,31.39)..controls(45.57,34.35)and(49.12,37.72)..(50.86,39.45)..controls(52.61,41.18)and(52.54,41.26)..(52.44,41.28)..controls(52.34,41.31)and(52.2,41.27)..(51.85,39.34)..controls(51.49,37.42)and(50.91,33.6)..(50.36,30.39)..controls(49.81,27.18)and(49.3,24.58)..(48.67,21.96)..controls(48.05,19.34)and(47.32,16.71)..(46.97,15.36)..controls(46.61,14.01)and(46.64,13.94)..(45.84,15.48)--cycle;
\path[fill=pwSeq] (82.06,20.3)..controls(84.33,21.31)and(87.01,22.72)..(89.12,22.34)..controls(91.23,21.96)and(92.76,19.8)..(91.52,17.52)..controls(90.28,15.23)and(86.26,12.83)..(83.23,12.9)..controls(80.19,12.97)and(78.15,15.52)..(78.05,17.1)..controls(77.95,18.68)and(79.8,19.29)..(82.06,20.3)--cycle;
\draw[ipeheavier] (24.65,25.1)..controls(28.65,9.1)and(88.65,9.1)..(92.65,25.1);
\draw[ipeheavier] (24.57,25.38)..controls(36.65,49.1)and(84.65,45.1)..(92.65,25.1);
\node[pwpole] at (24.87,25.28) {};
\node[pwpole] at (92.53,25.46) {};
\node[ipel] at (12.57,17.38) {$p_{1}$};
\pwdisks{1.8}{73.99/14.23}
\node[ipel] at (25.02,9.74) {${\sf S}_1$};
\node[ipel] at (56.27,24.3) {${\sf F}$};
\node[ipel] at (86.63,10.48) {${\sf S}$};
\node[ipel] at (36.01,23.57) {${\sf L}$};
\pwdisks{1.8}{51.76/41.08}
\node[ipel] at (33.71,47.34) {${\sf S}_1$};
\pwdisks{1.8}{33.45/35.34,46.64/13.73}
\node[ipel] at (18.76,32.33) {${\sf D}^*$};
\pwdisks{1.8}{69.37/40.51}
\node[ipel] at (80.65,40.91) {${\sf S}$};
\node[ipel] at (95.4,19.47) {$p_{2}$};
\pwdisks{1.8}{84.91/34.77}
\node[ipel] at (90.08,31.99) {${\sf D}^*$};}
\pwdeffig{IB21d}{%
\useasboundingbox (0,0) rectangle (112.85,49.3);
\path[fill=pwSeq] (76.12,42.31)..controls(78.42,41.76)and(81.49,40.69)..(82.57,38.95)..controls(83.65,37.2)and(82.73,34.79)..(80.11,34.26)..controls(77.49,33.73)and(73.17,35.1)..(71.33,36.86)..controls(69.48,38.61)and(70.11,40.77)..(71.19,41.83)..controls(72.28,42.9)and(73.81,42.87)..(76.12,42.31)--cycle;
\path[fill=pwDoor] (86.35,36.25)..controls(84.19,33.83)and(84.03,33.06)..(85.39,31.32)..controls(86.76,29.58)and(89.64,26.86)..(91.44,26.05)..controls(93.24,25.25)and(93.95,26.37)..(96.3,27.63)..controls(98.64,28.89)and(102.61,30.29)..(102.97,33.51)..controls(103.33,36.74)and(100.08,41.78)..(96.38,42.26)..controls(92.67,42.74)and(88.51,38.67)..(86.35,36.25)--cycle;
\pwdisks{1.8}{84.97/34.02}
\path[fill=pwDoor] (18.57,41.17)..controls(15.88,38.09)and(14.71,33.69)..(16.12,30.82)..controls(17.54,27.95)and(21.54,26.62)..(23.54,25.95)..controls(25.54,25.28)and(25.54,25.28)..(27.3,26.24)..controls(29.07,27.2)and(32.6,29.11)..(33.3,32.86)..controls(33.99,36.6)and(31.85,42.17)..(28.67,44.08)..controls(25.49,46)and(21.27,44.25)..(18.57,41.17)--cycle;
\path[fill=pwZone] (36.45,34.86)..controls(39.57,33.28)and(45.61,31.01)..(48.13,27.9)..controls(50.64,24.8)and(49.62,20.88)..(48.8,18.33)..controls(47.98,15.78)and(47.37,14.61)..(46.98,14.04)..controls(46.59,13.46)and(46.42,13.48)..(46.81,12.84)..controls(47.2,12.19)and(48.14,10.88)..(51.29,10.49)..controls(54.43,10.1)and(59.78,10.62)..(63.84,10.87)..controls(67.9,11.12)and(70.67,11.11)..(72.25,11.43)..controls(73.83,11.76)and(74.22,12.42)..(73.09,15.47)..controls(71.96,18.52)and(69.3,23.95)..(68.15,28.65)..controls(67,33.34)and(67.35,37.3)..(67.52,39.26)..controls(67.7,41.21)and(67.7,41.17)..(66.78,41.7)..controls(65.85,42.23)and(63.99,43.34)..(61.27,43.82)..controls(58.54,44.3)and(54.93,44.16)..(50.07,43.12)..controls(45.2,42.08)and(39.07,40.13)..(36.1,38.72)..controls(33.14,37.32)and(33.33,36.44)..(36.45,34.86)--cycle;
\path[fill=pwSeq] (35.02,21.77)..controls(36.78,21.05)and(37.48,20.6)..(39.19,19.75)..controls(40.91,18.9)and(43.64,17.65)..(45.11,15.9)..controls(46.57,14.15)and(46.76,11.89)..(43.15,11.84)..controls(39.53,11.78)and(32.1,13.91)..(28.88,16.39)..controls(25.66,18.86)and(26.65,21.67)..(28.55,22.58)..controls(30.45,23.49)and(33.27,22.5)..(35.02,21.77)--cycle;
\path[fill=pwCrossFill] (46.22,15.34)..controls(45.8,16.74)and(44.94,19.62)..(43.72,21.83)..controls(42.5,24.04)and(40.93,25.58)..(39.13,27.68)..controls(37.33,29.78)and(35.31,32.44)..(34.32,33.81)..controls(33.34,35.17)and(33.39,35.25)..(33.42,35.3)..controls(33.44,35.35)and(33.44,35.38)..(33.48,35.19)..controls(33.52,34.99)and(33.59,34.58)..(36.39,33.19)..controls(39.2,31.8)and(44.73,29.44)..(46.88,26.09)..controls(49.04,22.75)and(47.81,18.42)..(47.21,16.21)..controls(46.61,14.01)and(46.64,13.94)..(46.22,15.34)--cycle;
\path[fill=pwSeq] (82.06,20.3)..controls(84.33,21.31)and(87.01,22.72)..(89.12,22.34)..controls(91.23,21.96)and(92.76,19.8)..(91.52,17.52)..controls(90.28,15.23)and(86.26,12.83)..(83.23,12.9)..controls(80.19,12.97)and(78.15,15.52)..(78.05,17.1)..controls(77.95,18.68)and(79.8,19.29)..(82.06,20.3)--cycle;
\draw[ipeheavier] (24.65,25.1)..controls(28.65,9.1)and(88.65,9.1)..(92.65,25.1);
\draw[ipeheavier] (24.57,25.38)..controls(36.65,49.1)and(84.65,45.1)..(92.65,25.1);
\node[pwpole] at (24.87,25.28) {};
\node[pwpole] at (92.53,25.46) {};
\node[ipel] at (12.57,17.38) {$p_{1}$};
\pwdisks{1.8}{73.99/14.23}
\node[ipel] at (25.02,9.74) {${\sf S}_1$};
\node[ipel] at (56.27,24.3) {${\sf F}$};
\node[ipel] at (86.63,10.48) {${\sf S}$};
\pwdisks{1.8}{33.45/35.34,46.64/13.73}
\node[ipel] at (33.46,22.91) {${\sf L}$};
\node[ipel] at (19.22,32.43) {${\sf D}^*$};
\node[ipel] at (97.29,20.65) {$p_{2}$};
\node[ipel] at (81.4,40.54) {${\sf S}$};
\pwdisks{1.8}{67.34/40.99}
\node[ipel] at (90.07,31.7) {${\sf D}^*$};}
\pwdeffig{IB21ei}{%
\useasboundingbox (0,0) rectangle (220.85,50.06);
\path[fill=pwDoor] (89.73,47.77)..controls(84.63,47.13)and(82.13,46.61)..(81.73,44.42)..controls(81.34,42.23)and(83.04,38.37)..(84.05,35.06)..controls(85.05,31.75)and(85.34,29)..(86.83,27.1)..controls(88.31,25.2)and(90.98,24.16)..(93.47,23.92)..controls(95.95,23.67)and(98.24,24.23)..(100.25,24.9)..controls(102.25,25.57)and(103.97,26.35)..(105.58,30.55)..controls(107.19,34.74)and(108.69,42.34)..(105.6,45.76)..controls(102.51,49.18)and(94.82,48.41)..(89.73,47.77)--cycle;
\path[fill=pwDoor] (193.39,48.84)..controls(188.3,48.2)and(185.79,47.69)..(185.4,45.5)..controls(185,43.31)and(186.71,39.44)..(187.71,36.14)..controls(188.71,32.83)and(189.01,30.07)..(190.49,28.17)..controls(191.97,26.28)and(194.65,25.24)..(197.13,24.99)..controls(199.61,24.75)and(201.91,25.3)..(203.91,25.97)..controls(205.92,26.64)and(207.63,27.43)..(209.24,31.62)..controls(210.85,35.81)and(212.36,43.42)..(209.27,46.83)..controls(206.18,50.25)and(198.49,49.49)..(193.39,48.84)--cycle;
\path[fill=pwZone] (140.4,34.58)..controls(143.52,33)and(149.57,30.72)..(152.08,27.62)..controls(154.59,24.52)and(153.57,20.59)..(152.75,18.05)..controls(151.93,15.5)and(151.32,14.33)..(150.93,13.75)..controls(150.54,13.18)and(150.37,13.2)..(150.76,12.55)..controls(151.15,11.91)and(152.09,10.6)..(155.24,10.21)..controls(158.38,9.81)and(163.73,10.34)..(167.79,10.59)..controls(171.85,10.84)and(174.63,10.83)..(176.21,11.15)..controls(177.79,11.48)and(178.17,12.14)..(178.12,15.06)..controls(178.07,17.98)and(177.58,23.16)..(179.32,26.69)..controls(181.06,30.22)and(185.03,32.1)..(186.98,33.08)..controls(188.93,34.06)and(188.87,34.14)..(189.13,35.53)..controls(189.39,36.91)and(189.98,39.61)..(189.7,41.43)..controls(189.41,43.25)and(188.26,44.19)..(186.66,44.04)..controls(185.05,43.89)and(182.99,42.64)..(177.69,42.41)..controls(172.38,42.17)and(163.83,42.96)..(156.49,42.37)..controls(149.15,41.79)and(143.02,39.85)..(140.06,38.44)..controls(137.09,37.03)and(137.28,36.16)..(140.4,34.58)--cycle;
\path[fill=pwZone] (36.45,34.86)..controls(39.57,33.28)and(45.61,31.01)..(48.13,27.9)..controls(50.64,24.8)and(49.62,20.88)..(48.8,18.33)..controls(47.98,15.78)and(47.37,14.61)..(46.98,14.04)..controls(46.59,13.46)and(46.42,13.48)..(46.81,12.84)..controls(47.2,12.19)and(48.14,10.88)..(51.29,10.49)..controls(54.43,10.1)and(59.78,10.62)..(63.84,10.87)..controls(67.9,11.12)and(70.67,11.11)..(72.25,11.43)..controls(73.83,11.76)and(74.22,12.42)..(74.17,15.34)..controls(74.12,18.26)and(73.63,23.44)..(75.37,26.97)..controls(77.11,30.5)and(81.08,32.38)..(83.03,33.36)..controls(84.98,34.34)and(84.92,34.42)..(85.18,35.81)..controls(85.44,37.2)and(86.03,39.89)..(85.75,41.71)..controls(85.46,43.53)and(84.31,44.48)..(82.7,44.32)..controls(81.1,44.17)and(79.04,42.92)..(73.74,42.69)..controls(68.43,42.46)and(59.88,43.24)..(52.54,42.66)..controls(45.2,42.08)and(39.07,40.13)..(36.1,38.72)..controls(33.14,37.32)and(33.33,36.44)..(36.45,34.86)--cycle;
\path[fill=pwDoor] (18.57,41.17)..controls(15.88,38.09)and(14.71,33.69)..(16.12,30.82)..controls(17.54,27.95)and(21.54,26.62)..(23.54,25.95)..controls(25.54,25.28)and(25.54,25.28)..(27.3,26.24)..controls(29.07,27.2)and(32.6,29.11)..(33.3,32.86)..controls(33.99,36.6)and(31.85,42.17)..(28.67,44.08)..controls(25.49,46)and(21.27,44.25)..(18.57,41.17)--cycle;
\path[fill=pwSeq] (35.02,21.77)..controls(36.78,21.05)and(37.48,20.6)..(39.19,19.75)..controls(40.91,18.9)and(43.64,17.65)..(45.11,15.9)..controls(46.57,14.15)and(46.76,11.89)..(43.15,11.84)..controls(39.53,11.78)and(32.1,13.91)..(28.88,16.39)..controls(25.66,18.86)and(26.65,21.67)..(28.55,22.58)..controls(30.45,23.49)and(33.27,22.5)..(35.02,21.77)--cycle;
\path[fill=pwCrossFill] (46.22,15.34)..controls(45.8,16.74)and(44.94,19.62)..(43.72,21.83)..controls(42.5,24.04)and(40.93,25.58)..(39.13,27.68)..controls(37.33,29.78)and(35.31,32.44)..(34.32,33.81)..controls(33.34,35.17)and(33.39,35.25)..(33.42,35.3)..controls(33.44,35.35)and(33.44,35.38)..(33.48,35.19)..controls(33.52,34.99)and(33.59,34.58)..(36.39,33.19)..controls(39.2,31.8)and(44.73,29.44)..(46.88,26.09)..controls(49.04,22.75)and(47.81,18.42)..(47.21,16.21)..controls(46.61,14.01)and(46.64,13.94)..(46.22,15.34)--cycle;
\path[fill=pwSeq] (82.06,20.3)..controls(84.33,21.31)and(87.01,22.72)..(89.12,22.34)..controls(91.23,21.96)and(92.76,19.8)..(91.52,17.52)..controls(90.28,15.23)and(86.26,12.83)..(83.23,12.9)..controls(80.19,12.97)and(78.15,15.52)..(78.05,17.1)..controls(77.95,18.68)and(79.8,19.29)..(82.06,20.3)--cycle;
\draw[ipeheavier] (24.65,25.1)..controls(28.65,9.1)and(88.65,9.1)..(92.65,25.1);
\draw[ipeheavier] (24.57,25.38)..controls(36.65,49.1)and(84.65,45.1)..(92.65,25.1);
\node[pwpole] at (24.87,25.28) {};
\node[ipel] at (12.57,17.38) {$p_{1}$};
\pwdisks{1.8}{73.99/14.23}
\node[ipel] at (25.02,9.74) {${\sf S}_1$};
\node[ipel] at (56.27,24.3) {${\sf F}_1$};
\node[ipel] at (86.63,10.48) {${\sf S}$};
\pwdisks{1.8}{33.45/35.34,46.64/13.73}
\node[ipel] at (33.46,22.91) {${\sf L}$};
\node[ipel] at (19.22,32.43) {${\sf D}^*$};
\node[ipel] at (95.51,17.39) {$p_{2}$};
\path[fill=pwDoor] (122.57,41.17)..controls(119.88,38.09)and(118.71,33.69)..(120.12,30.82)..controls(121.54,27.95)and(125.54,26.62)..(127.54,25.95)..controls(129.54,25.28)and(129.54,25.28)..(131.3,26.24)..controls(133.07,27.2)and(136.6,29.11)..(137.3,32.86)..controls(137.99,36.6)and(135.85,42.17)..(132.67,44.08)..controls(129.49,46)and(125.27,44.25)..(122.57,41.17)--cycle;
\path[fill=pwSeq] (139.02,21.77)..controls(140.78,21.05)and(141.48,20.6)..(143.19,19.75)..controls(144.91,18.9)and(147.64,17.65)..(149.11,15.9)..controls(150.57,14.15)and(150.76,11.89)..(147.15,11.84)..controls(143.53,11.78)and(136.1,13.91)..(132.88,16.39)..controls(129.66,18.86)and(130.65,21.67)..(132.55,22.58)..controls(134.45,23.49)and(137.27,22.5)..(139.02,21.77)--cycle;
\path[fill=pwCrossFill] (150.22,15.34)..controls(149.8,16.74)and(148.94,19.62)..(147.72,21.83)..controls(146.5,24.04)and(144.93,25.58)..(143.13,27.68)..controls(141.33,29.78)and(139.31,32.44)..(138.32,33.81)..controls(137.34,35.17)and(137.39,35.25)..(137.42,35.3)..controls(137.44,35.35)and(137.44,35.38)..(137.48,35.19)..controls(137.52,34.99)and(137.59,34.58)..(140.39,33.19)..controls(143.2,31.8)and(148.73,29.44)..(150.88,26.09)..controls(153.04,22.75)and(151.81,18.42)..(151.21,16.21)..controls(150.61,14.01)and(150.64,13.94)..(150.22,15.34)--cycle;
\path[fill=pwSeq] (186.06,20.3)..controls(188.33,21.31)and(191.01,22.72)..(193.12,22.34)..controls(195.23,21.96)and(196.76,19.8)..(195.52,17.52)..controls(194.28,15.23)and(190.26,12.83)..(187.23,12.9)..controls(184.19,12.97)and(182.15,15.52)..(182.05,17.1)..controls(181.95,18.68)and(183.8,19.29)..(186.06,20.3)--cycle;
\draw[ipeheavier] (128.65,25.1)..controls(132.65,9.1)and(192.65,9.1)..(196.65,25.1);
\draw[ipeheavier] (128.57,25.38)..controls(140.65,49.1)and(188.65,45.1)..(196.65,25.1);
\node[pwpole] at (128.87,25.28) {};
\node[ipel] at (116.57,17.38) {$p_{1}$};
\pwdisks{1.8}{177.99/14.23}
\node[ipel] at (129.02,9.74) {${\sf S}_1$};
\node[ipel] at (160.27,24.3) {${\sf F}_1$};
\node[ipel] at (190.63,10.48) {${\sf S}$};
\pwdisks{1.8}{137.45/35.34,150.64/13.73}
\node[ipel] at (137.46,22.91) {${\sf L}$};
\node[ipel] at (123.22,32.43) {${\sf D}^*$};
\node[ipel] at (199.51,17.39) {$p_{2}$};
\node[ipel] at (94.19,27.4) {${\sf L}$};
\node[ipel] at (96.31,39.16) {${\sf R}_{1}$};
\path[fill=pwCat] (88.94,38.63)--(90.01,45.84)--(96.15,47.19)--(96.18,41.59)--cycle;
\pwdisks{1.8}{89.04/38.84}
\path[fill=pwLateral] (195.95,25.69)..controls(195.26,25.87)and(193.89,26.25)..(192.76,27.16)..controls(191.62,28.06)and(190.71,29.49)..(190.18,30.74)..controls(189.65,32)and(189.5,33.08)..(189.38,33.62)..controls(189.26,34.16)and(189.17,34.16)..(190.05,33.93)..controls(190.93,33.7)and(192.77,33.24)..(194.15,32.38)..controls(195.54,31.52)and(196.48,30.26)..(196.85,29.1)..controls(197.23,27.95)and(197.04,26.9)..(196.92,26.33)..controls(196.8,25.76)and(196.75,25.66)..(196.71,25.6)..controls(196.67,25.53)and(196.64,25.51)..(195.95,25.69)--cycle;
\node[ipel] at (198.19,27.4) {${\sf L}^*$};
\node[pwpole] at (196.53,25.46) {};
\pwdisks{1.8}{188.91/34.43}
\path[fill=pwLateral] (91.95,25.69)..controls(91.26,25.87)and(89.89,26.25)..(88.76,27.16)..controls(87.62,28.06)and(86.71,29.49)..(86.18,30.74)..controls(85.65,32)and(85.5,33.08)..(85.38,33.62)..controls(85.26,34.16)and(85.17,34.16)..(86.05,33.93)..controls(86.93,33.7)and(88.77,33.24)..(90.15,32.38)..controls(91.54,31.52)and(92.48,30.26)..(92.85,29.1)..controls(93.23,27.95)and(93.04,26.9)..(92.92,26.33)..controls(92.8,25.76)and(92.75,25.66)..(92.71,25.6)..controls(92.67,25.53)and(92.64,25.51)..(91.95,25.69)--cycle;
\pwdisks{1.8}{84.91/34.43}
\node[pwpole] at (92.53,25.46) {};
\draw[ipeheavier] (89.06,38.92)--(84.9,34.54);}
\pwdeffig{IB21eii}{%
\useasboundingbox (0,0) rectangle (274.21,49.47);
\path[fill=pwLateral] (218.37,38.89)..controls(216.87,38.85)and(217,38.87)..(217.86,38.2)..controls(218.73,37.54)and(220.34,36.18)..(221.71,35.19)..controls(223.08,34.19)and(224.22,33.56)..(225.64,32.82)..controls(227.06,32.08)and(228.76,31.23)..(230.52,30.22)..controls(232.27,29.21)and(234.07,28.04)..(235.19,27.4)..controls(236.32,26.77)and(236.77,26.68)..(236.51,28.32)..controls(236.25,29.96)and(235.28,33.35)..(233.42,35.44)..controls(231.57,37.53)and(228.84,38.34)..(225.91,38.69)..controls(222.99,39.04)and(219.87,38.93)..(218.37,38.89)--cycle;
\path[fill=pwLateral] (215.53,37.72)..controls(216.81,38.85)and(216.77,38.73)..(215.95,38.81)..controls(215.14,38.89)and(213.56,39.16)..(210.77,38.94)..controls(207.98,38.72)and(203.98,38)..(201.26,36.83)..controls(198.55,35.65)and(197.1,34.02)..(196.56,32.18)..controls(196.01,30.34)and(196.36,28.3)..(196.53,27.27)..controls(196.7,26.25)and(196.7,26.25)..(197.78,26.81)..controls(198.86,27.36)and(201.02,28.48)..(203.07,29.41)..controls(205.12,30.34)and(207.07,31.08)..(209.35,32.64)..controls(211.63,34.2)and(214.24,36.59)..(215.53,37.72)--cycle;
\path[fill=pwLock] (216.86,39.2)..controls(212.32,45.36)and(213.68,47.77)..(215.16,48.5)..controls(216.65,49.23)and(218.27,48.29)..(218.85,46.98)..controls(219.43,45.67)and(218.97,44)..(217.12,39.59);
\path[fill=pwDCat] (132.63,38.88)--(128.19,48.2)--(136.96,48.19)--cycle;
\path[fill=pwCat] (44.95,36.52)--(41.94,44.68)--(45.4,48.48)--(48.77,44.63)--cycle;
\path[fill=pwLateral] (46.32,37.75)..controls(44.82,37.71)and(44.95,37.73)..(45.81,37.06)..controls(46.68,36.39)and(48.29,35.04)..(49.66,34.04)..controls(51.03,33.05)and(52.17,32.41)..(53.59,31.67)..controls(55.01,30.93)and(56.71,30.09)..(58.46,29.08)..controls(60.22,28.07)and(62.01,26.89)..(63.14,26.26)..controls(64.27,25.63)and(64.72,25.53)..(64.46,27.18)..controls(64.2,28.82)and(63.23,32.2)..(61.37,34.3)..controls(59.52,36.39)and(56.79,37.19)..(53.86,37.54)..controls(50.94,37.89)and(47.82,37.79)..(46.32,37.75)--cycle;
\path[fill=pwZone] (42.18,26.38)..controls(40.63,22.36)and(38.2,17.97)..(38.07,15.13)..controls(37.94,12.28)and(40.12,10.99)..(43.02,10.54)..controls(45.93,10.09)and(49.58,10.49)..(53.14,11.55)..controls(56.71,12.62)and(60.2,14.35)..(62.08,16.66)..controls(63.95,18.97)and(64.21,21.85)..(64.4,23.38)..controls(64.59,24.91)and(64.72,25.08)..(64.66,25.18)..controls(64.6,25.28)and(64.35,25.31)..(62.66,23.86)..controls(60.98,22.41)and(57.86,19.48)..(55.2,18.82)..controls(52.55,18.15)and(50.36,19.74)..(48.71,23.29)..controls(47.07,26.83)and(45.96,32.33)..(45.45,35.05)..controls(44.93,37.78)and(45.01,37.74)..(44.71,35.89)..controls(44.41,34.05)and(43.74,30.4)..(42.18,26.38)--cycle;
\path[fill=pwSeq] (34.71,21.57)..controls(36.15,20.64)and(36.22,19.77)..(35.7,18.21)..controls(35.18,16.65)and(34.06,14.4)..(31.92,14.15)..controls(29.77,13.9)and(26.61,15.65)..(25.73,17.7)..controls(24.85,19.76)and(26.24,22.12)..(28.35,22.8)..controls(30.45,23.49)and(33.27,22.5)..(34.71,21.57)--cycle;
\draw[ipeheavier] (24.65,25.1)..controls(32.65,9.1)and(60.65,9.1)..(64.65,25.1);
\path[fill=pwLateral] (43.47,36.58)..controls(44.76,37.71)and(44.71,37.59)..(43.87,37.81)..controls(43.03,38.02)and(41.38,38.58)..(38.59,38.35)..controls(35.8,38.13)and(31.87,37.13)..(29.18,35.82)..controls(26.49,34.51)and(25.05,32.88)..(24.51,31.04)..controls(23.96,29.2)and(24.31,27.15)..(24.48,26.13)..controls(24.65,25.1)and(24.65,25.1)..(25.73,25.66)..controls(26.81,26.22)and(28.96,27.34)..(31.02,28.26)..controls(33.07,29.19)and(35.02,29.93)..(37.3,31.5)..controls(39.58,33.06)and(42.19,35.44)..(43.47,36.58)--cycle;
\draw[ipeheavier] (24.57,25.38)..controls(28.65,41.1)and(60.65,41.1)..(64.65,25.1);
\node[pwpole] at (24.87,25.28) {};
\node[pwpole] at (64.53,25.46) {};
\node[ipel] at (69.29,20.65) {$p_{2}$};
\pwdisks{1.8}{44.65/37.1}
\node[ipel] at (22.42,36.73) {${\sf L}$};
\node[ipel] at (11.73,23.95) {$p_{1}$};
\node[ipel] at (24.28,9.47) {${\sf S}$};
\pwdisks{1.8}{37.76/14.65}
\path[fill=pwLateral] (134.37,38.89)..controls(132.87,38.85)and(133,38.87)..(133.86,38.2)..controls(134.73,37.54)and(136.34,36.18)..(137.71,35.19)..controls(139.08,34.19)and(140.22,33.56)..(141.64,32.82)..controls(143.06,32.08)and(144.76,31.23)..(146.52,30.22)..controls(148.27,29.21)and(150.07,28.04)..(151.19,27.4)..controls(152.32,26.77)and(152.77,26.68)..(152.51,28.32)..controls(152.25,29.96)and(151.28,33.35)..(149.42,35.44)..controls(147.57,37.53)and(144.84,38.34)..(141.91,38.69)..controls(138.99,39.04)and(135.87,38.93)..(134.37,38.89)--cycle;
\path[fill=pwZone] (130.23,27.52)..controls(128.68,23.5)and(126.25,19.11)..(126.12,16.27)..controls(125.99,13.43)and(128.17,12.13)..(131.08,11.68)..controls(133.99,11.23)and(137.63,11.63)..(141.2,12.7)..controls(144.76,13.76)and(148.26,15.49)..(150.13,17.8)..controls(152,20.11)and(152.26,23)..(152.45,24.52)..controls(152.64,26.05)and(152.77,26.22)..(152.71,26.32)..controls(152.65,26.42)and(152.4,26.45)..(150.71,25)..controls(149.03,23.55)and(145.91,20.63)..(143.25,19.96)..controls(140.6,19.29)and(138.41,20.89)..(136.76,24.43)..controls(135.12,27.98)and(134.01,33.47)..(133.5,36.2)..controls(132.98,38.92)and(133.06,38.88)..(132.76,37.04)..controls(132.46,35.19)and(131.79,31.54)..(130.23,27.52)--cycle;
\path[fill=pwSeq] (122.76,22.71)..controls(124.2,21.78)and(124.28,20.91)..(123.75,19.35)..controls(123.23,17.79)and(122.11,15.54)..(119.97,15.29)..controls(117.83,15.04)and(114.66,16.79)..(113.78,18.85)..controls(112.9,20.9)and(114.3,23.26)..(116.4,23.95)..controls(118.51,24.63)and(121.32,23.64)..(122.76,22.71)--cycle;
\draw[ipeheavier] (112.7,26.25)..controls(120.7,10.25)and(148.7,10.25)..(152.7,26.25);
\path[fill=pwLateral] (131.53,37.72)..controls(132.81,38.85)and(132.77,38.73)..(131.95,38.81)..controls(131.14,38.89)and(129.56,39.16)..(126.77,38.94)..controls(123.98,38.72)and(119.98,38)..(117.26,36.83)..controls(114.55,35.65)and(113.11,34.02)..(112.56,32.18)..controls(112.01,30.34)and(112.36,28.3)..(112.53,27.27)..controls(112.7,26.25)and(112.7,26.25)..(113.78,26.81)..controls(114.86,27.36)and(117.02,28.48)..(119.07,29.41)..controls(121.12,30.34)and(123.08,31.08)..(125.35,32.64)..controls(127.63,34.2)and(130.24,36.59)..(131.53,37.72)--cycle;
\draw[ipeheavier] (112.62,26.53)..controls(116.7,42.25)and(148.7,42.25)..(152.7,26.25);
\node[pwpole] at (112.92,26.42) {};
\node[pwpole] at (152.58,26.61) {};
\node[ipel] at (157.34,21.8) {$p_{2}$};
\pwdisks{1.8}{132.7/38.25}
\node[ipel] at (110.48,37.88) {${\sf L}$};
\node[ipel] at (99.78,25.09) {$p_{1}$};
\node[ipel] at (112.34,10.61) {${\sf S}$};
\pwdisks{1.8}{125.81/15.8}
\node[ipel] at (139.38,5.21) {${\sf seq}_{\geq 1}({\sf LHS})$};
\node[ipel] at (59.33,8.06) {${\sf seq}_{\geq 1}({\sf LHS})$};
\node[ipel] at (63.09,33.58) {${\sf L}$};
\node[ipel] at (49.23,41.54) {${\sf R}_{2}$};
\node[ipel] at (137.53,40.97) {${\sf Z}^*$};
\node[ipel] at (150.15,35.1) {${\sf L}$};
\path[fill=pwZone] (214.23,27.52)..controls(212.68,23.5)and(210.25,19.11)..(210.12,16.27)..controls(209.99,13.43)and(212.17,12.13)..(215.08,11.68)..controls(217.99,11.23)and(221.63,11.63)..(225.2,12.7)..controls(228.76,13.76)and(232.26,15.49)..(234.13,17.8)..controls(236,20.11)and(236.26,23)..(236.45,24.52)..controls(236.64,26.05)and(236.77,26.22)..(236.71,26.32)..controls(236.65,26.42)and(236.4,26.45)..(234.71,25)..controls(233.03,23.55)and(229.91,20.63)..(227.25,19.96)..controls(224.6,19.29)and(222.41,20.89)..(220.76,24.43)..controls(219.12,27.98)and(218.01,33.47)..(217.5,36.2)..controls(216.98,38.92)and(217.06,38.88)..(216.76,37.04)..controls(216.46,35.19)and(215.79,31.54)..(214.23,27.52)--cycle;
\path[fill=pwSeq] (206.76,22.71)..controls(208.2,21.78)and(208.28,20.91)..(207.75,19.35)..controls(207.23,17.79)and(206.11,15.54)..(203.97,15.29)..controls(201.83,15.04)and(198.66,16.79)..(197.78,18.85)..controls(196.9,20.9)and(198.3,23.26)..(200.4,23.95)..controls(202.51,24.63)and(205.32,23.64)..(206.76,22.71)--cycle;
\draw[ipeheavier] (196.7,26.25)..controls(204.7,10.25)and(232.7,10.25)..(236.7,26.25);
\draw[ipeheavier] (196.62,26.53)..controls(200.7,42.25)and(232.7,42.25)..(236.7,26.25);
\node[pwpole] at (196.92,26.42) {};
\node[pwpole] at (236.58,26.61) {};
\node[ipel] at (241.34,21.8) {$p_{2}$};
\pwdisks{1.8}{216.7/38.25}
\node[ipel] at (183.78,25.09) {$p_{1}$};
\node[ipel] at (196.34,10.61) {${\sf S}$};
\pwdisks{1.8}{209.81/15.8}
\node[ipel] at (223.38,5.21) {${\sf seq}_{\geq 1}({\sf LHS})$};
\node[ipel] at (203.85,41.01) {${\sf H}$};
\node[ipel] at (229.55,39.89) {${\sf L}^*$};
\node[ipel] at (192.53,38.93) {${\sf L}^*$};}
\pwdeffig{IB22aiix}{%
\useasboundingbox (0,0) rectangle (196.84,51.26);
\path[fill=pwDoorTrivial] (73.67,37.58)..controls(71.1,36.37)and(73.03,35.25)..(73.69,32.9)..controls(74.35,30.56)and(73.74,26.99)..(75.25,24.58)..controls(76.76,22.18)and(80.39,20.95)..(82.18,20.32)..controls(83.97,19.69)and(83.92,19.67)..(85.16,20)..controls(86.4,20.32)and(88.93,20.98)..(90.02,24.61)..controls(91.11,28.24)and(90.75,34.82)..(87.04,37.46)..controls(83.32,40.1)and(76.25,38.8)..(73.67,37.58)--cycle;
\path[fill=pwDoorTrivial] (173.62,39.05)..controls(170.68,36.78)and(172.61,35.66)..(173.27,33.31)..controls(173.93,30.96)and(173.32,27.39)..(174.83,24.99)..controls(176.33,22.59)and(179.96,21.36)..(181.75,20.73)..controls(183.54,20.1)and(183.5,20.08)..(184.74,20.4)..controls(185.98,20.73)and(188.51,21.39)..(189.97,26.08)..controls(191.43,30.77)and(191.81,39.49)..(188.1,42.13)..controls(184.38,44.77)and(176.56,41.33)..(173.62,39.05)--cycle;
\path[fill=pwDoor] (7.04,35.78)..controls(4.79,32.87)and(4.64,28.32)..(6.57,25.38)..controls(8.49,22.44)and(12.49,21.11)..(14.49,20.44)..controls(16.49,19.78)and(16.49,19.78)..(17.55,20.15)..controls(18.61,20.52)and(20.72,21.27)..(20.97,24.84)..controls(21.23,28.41)and(19.63,34.82)..(16.64,37.38)..controls(13.66,39.95)and(9.3,38.69)..(7.04,35.78)--cycle;
\path[fill=pwZone] (56,32.06)..controls(55.25,29.34)and(53.98,24.27)..(51.15,20.45)..controls(48.32,16.62)and(43.93,14.03)..(41.43,12.15)..controls(38.94,10.27)and(38.32,9.11)..(37.93,8.53)..controls(37.54,7.96)and(37.38,7.97)..(37.77,7.33)..controls(38.15,6.69)and(39.1,5.38)..(42.24,4.98)..controls(45.39,4.59)and(50.74,5.11)..(54.8,5.36)..controls(58.86,5.62)and(61.63,5.6)..(63.21,5.93)..controls(64.79,6.25)and(65.18,6.92)..(65.26,9.53)..controls(65.34,12.13)and(65.11,16.68)..(66.73,20.31)..controls(68.36,23.93)and(71.83,26.62)..(73.89,29.42)..controls(75.96,32.21)and(76.61,35.12)..(73.66,36.6)..controls(70.71,38.08)and(64.16,38.14)..(60.81,37.73)..controls(57.47,37.31)and(57.33,36.42)..(57.15,35.79)..controls(56.97,35.16)and(56.75,34.78)..(56,32.06)--cycle;
\path[fill=pwPencilFill] (27.3,22.62)..controls(30.22,24.17)and(31.69,26.36)..(32.24,28.6)..controls(32.8,30.85)and(32.44,33.13)..(32.33,34.48)..controls(32.22,35.82)and(32.36,36.22)..(33.91,36.57)..controls(35.45,36.91)and(38.41,37.21)..(40.07,36.99)..controls(41.74,36.77)and(42.11,36.05)..(42.39,33.41)..controls(42.68,30.78)and(42.87,26.23)..(38.39,23.57)..controls(33.9,20.91)and(24.74,20.13)..(20.16,19.73)..controls(15.59,19.33)and(15.61,19.31)..(17.81,19.74)..controls(20,20.18)and(24.38,21.08)..(27.3,22.62)--cycle;
\path[fill=pwSeq] (45.02,40.32)..controls(46.72,40.63)and(49.4,40.7)..(51.1,40.39)..controls(52.8,40.09)and(53.52,39.39)..(53.47,37.88)..controls(53.42,36.37)and(52.6,34.05)..(50.44,32.99)..controls(48.29,31.92)and(44.8,32.12)..(43.14,33.32)..controls(41.49,34.52)and(41.67,36.72)..(42.13,38.09)..controls(42.59,39.46)and(43.32,40.01)..(45.02,40.32)--cycle;
\path[fill=pwSeq] (26.95,36.11)..controls(28.63,36.38)and(29.22,35.45)..(29.97,34.02)..controls(30.72,32.59)and(31.62,30.66)..(30.96,29.07)..controls(30.29,27.49)and(28.05,26.25)..(25.92,26.95)..controls(23.79,27.64)and(21.77,30.27)..(22.14,32.31)..controls(22.51,34.36)and(25.28,35.84)..(26.95,36.11)--cycle;
\draw[ipeheavier] (15.53,19.88)..controls(27.61,43.6)and(75.61,39.6)..(83.61,19.6);
\path[fill=pwCrossFill] (38.01,9.98)..controls(38.43,11.53)and(39.25,14.71)..(40.63,17.89)..controls(42.02,21.06)and(43.97,24.25)..(46.68,27.21)..controls(49.4,30.18)and(52.87,32.92)..(54.64,34.33)..controls(56.41,35.74)and(56.47,35.82)..(56.55,35.88)..controls(56.63,35.93)and(56.73,35.95)..(55.93,33.88)..controls(55.13,31.81)and(53.44,27.64)..(51.7,24.91)..controls(49.96,22.17)and(48.17,20.87)..(45.81,18.39)..controls(43.44,15.9)and(40.49,12.24)..(39.03,10.37)..controls(37.57,8.51)and(37.59,8.43)..(38.01,9.98)--cycle;
\path[fill=pwLock] (56.76,35.78)..controls(52.22,41.95)and(53.58,44.36)..(55.27,45.25)..controls(56.96,46.14)and(58.99,45.51)..(59.47,44.12)..controls(59.95,42.73)and(58.87,40.58)..(57.02,36.18);
\path[fill=pwSeq] (25.98,16.27)..controls(27.73,15.55)and(28.43,15.09)..(30.15,14.24)..controls(31.87,13.39)and(34.6,12.15)..(36.06,10.4)..controls(37.53,8.65)and(37.72,6.39)..(34.1,6.33)..controls(30.48,6.27)and(23.05,8.41)..(19.83,10.88)..controls(16.61,13.35)and(17.61,16.16)..(19.51,17.07)..controls(21.41,17.98)and(24.22,16.99)..(25.98,16.27)--cycle;
\path[fill=pwSeq] (73.02,14.8)..controls(75.28,15.81)and(77.97,17.21)..(80.08,16.83)..controls(82.19,16.45)and(83.72,14.29)..(82.48,12.01)..controls(81.24,9.73)and(77.22,7.32)..(74.18,7.39)..controls(71.15,7.46)and(69.1,10.01)..(69,11.59)..controls(68.9,13.17)and(70.75,13.79)..(73.02,14.8)--cycle;
\draw[ipeheavier] (15.61,19.6)..controls(19.61,3.6)and(79.61,3.6)..(83.61,19.6);
\node[pwpole] at (15.83,19.77) {};
\node[ipel] at (3.53,11.88) {$p_{1}$};
\pwdisks{1.8}{64.95/8.72}
\node[ipel] at (15.98,4.24) {${\sf S}_1$};
\node[ipel] at (77.59,4.97) {${\sf S}$};
\pwdisks{1.8}{37.6/8.22}
\node[ipel] at (86.35,13.97) {$p_{2}$};
\pwdisks{1.8}{21.26/27.19}
\node[ipel] at (19.95,36.63) {${\sf S}$};
\pwdisks{1.8}{41.56/35.78,56.42/35.61,33.21/33.7}
\node[ipel] at (34.52,25.41) {${\sf P}$};
\node[ipel] at (33.52,13.72) {${\sf L}$};
\node[ipel] at (55.14,12.68) {${\sf F}$};
\node[ipel] at (42.01,43.34) {${\sf S}_1$};
\node[ipel] at (61.58,38.85) {${\sf H}$};
\path[fill=pwDoor] (107.71,35.81)..controls(105.46,32.9)and(104.98,28.34)..(106.73,25.39)..controls(108.49,22.44)and(112.49,21.11)..(114.49,20.44)..controls(116.49,19.78)and(116.49,19.78)..(117.55,20.15)..controls(118.61,20.52)and(120.72,21.27)..(120.97,24.84)..controls(121.23,28.41)and(119.63,34.82)..(116.81,37.39)..controls(114,39.97)and(109.97,38.71)..(107.71,35.81)--cycle;
\path[fill=pwZone] (156,32.06)..controls(155.25,29.34)and(153.98,24.27)..(151.15,20.45)..controls(148.32,16.62)and(143.93,14.03)..(141.43,12.15)..controls(138.94,10.27)and(138.32,9.11)..(137.93,8.53)..controls(137.54,7.96)and(137.38,7.97)..(137.77,7.33)..controls(138.15,6.69)and(139.1,5.38)..(142.24,4.98)..controls(145.39,4.59)and(150.74,5.11)..(154.8,5.36)..controls(158.86,5.62)and(161.63,5.6)..(163.21,5.93)..controls(164.79,6.25)and(165.18,6.92)..(165.26,9.53)..controls(165.34,12.13)and(165.11,16.68)..(166.73,20.31)..controls(168.36,23.93)and(171.83,26.62)..(173.57,28.55)..controls(175.31,30.48)and(175.32,31.65)..(175.35,33.07)..controls(175.38,34.5)and(175.44,36.18)..(172.48,37.08)..controls(169.53,37.98)and(163.57,38.09)..(160.52,37.7)..controls(157.47,37.31)and(157.33,36.42)..(157.15,35.79)..controls(156.97,35.16)and(156.75,34.78)..(156,32.06)--cycle;
\path[fill=pwPencilFill] (127.3,22.62)..controls(130.22,24.17)and(131.69,26.36)..(132.24,28.6)..controls(132.8,30.85)and(132.44,33.13)..(132.33,34.48)..controls(132.22,35.82)and(132.36,36.22)..(133.91,36.57)..controls(135.45,36.91)and(138.41,37.21)..(140.07,36.99)..controls(141.74,36.77)and(142.11,36.05)..(142.39,33.41)..controls(142.68,30.78)and(142.87,26.23)..(138.39,23.57)..controls(133.9,20.91)and(124.74,20.13)..(120.16,19.73)..controls(115.59,19.33)and(115.61,19.31)..(117.81,19.74)..controls(120,20.18)and(124.38,21.08)..(127.3,22.62)--cycle;
\path[fill=pwSeq] (145.02,40.32)..controls(146.72,40.63)and(149.4,40.7)..(151.1,40.39)..controls(152.8,40.09)and(153.52,39.39)..(153.47,37.88)..controls(153.42,36.37)and(152.6,34.05)..(150.44,32.99)..controls(148.29,31.92)and(144.8,32.12)..(143.14,33.32)..controls(141.49,34.52)and(141.67,36.72)..(142.13,38.09)..controls(142.59,39.46)and(143.32,40.01)..(145.02,40.32)--cycle;
\path[fill=pwSeq] (126.95,36.11)..controls(128.63,36.38)and(129.22,35.45)..(129.97,34.02)..controls(130.72,32.59)and(131.62,30.66)..(130.96,29.07)..controls(130.29,27.49)and(128.05,26.25)..(125.92,26.95)..controls(123.79,27.64)and(121.77,30.27)..(122.14,32.31)..controls(122.51,34.36)and(125.28,35.84)..(126.95,36.11)--cycle;
\draw[ipeheavier] (115.53,19.88)..controls(127.77,37.56)and(147.34,40.9)..(174.25,29.89);
\path[fill=pwCrossFill] (138.01,9.98)..controls(138.43,11.53)and(139.25,14.71)..(140.63,17.89)..controls(142.02,21.06)and(143.97,24.25)..(146.68,27.21)..controls(149.4,30.18)and(152.87,32.92)..(154.64,34.33)..controls(156.41,35.74)and(156.47,35.82)..(156.55,35.88)..controls(156.63,35.93)and(156.73,35.95)..(155.93,33.88)..controls(155.13,31.81)and(153.44,27.64)..(151.7,24.91)..controls(149.96,22.17)and(148.17,20.87)..(145.81,18.39)..controls(143.44,15.9)and(140.49,12.24)..(139.03,10.37)..controls(137.57,8.51)and(137.59,8.43)..(138.01,9.98)--cycle;
\path[fill=pwLock] (156.76,35.78)..controls(152.22,41.95)and(153.58,44.36)..(155.27,45.25)..controls(156.96,46.14)and(158.99,45.51)..(159.47,44.12)..controls(159.94,42.73)and(158.87,40.58)..(157.02,36.18);
\path[fill=pwSeq] (125.98,16.27)..controls(127.73,15.55)and(128.43,15.09)..(130.15,14.24)..controls(131.87,13.39)and(134.6,12.15)..(136.06,10.4)..controls(137.53,8.65)and(137.72,6.39)..(134.1,6.33)..controls(130.48,6.27)and(123.05,8.41)..(119.83,10.88)..controls(116.61,13.35)and(117.61,16.16)..(119.51,17.07)..controls(121.41,17.98)and(124.22,16.99)..(125.98,16.27)--cycle;
\path[fill=pwSeq] (173.02,14.8)..controls(175.28,15.81)and(177.97,17.21)..(180.08,16.83)..controls(182.19,16.45)and(183.72,14.29)..(182.48,12.01)..controls(181.24,9.73)and(177.22,7.32)..(174.18,7.39)..controls(171.15,7.46)and(169.1,10.01)..(169,11.59)..controls(168.9,13.17)and(170.75,13.79)..(173.02,14.8)--cycle;
\draw[ipeheavier] (115.61,19.6)..controls(119.61,3.6)and(179.61,3.6)..(183.61,19.6);
\node[pwpole] at (115.83,19.77) {};
\node[ipel] at (103.53,11.88) {$p_{1}$};
\pwdisks{1.8}{164.95/8.72}
\node[ipel] at (115.98,4.24) {${\sf S}_1$};
\node[ipel] at (177.59,4.97) {${\sf S}$};
\pwdisks{1.8}{137.6/8.22}
\node[ipel] at (186.35,13.97) {$p_{2}$};
\pwdisks{1.8}{121.26/27.19}
\node[ipel] at (119.95,36.63) {${\sf S}$};
\pwdisks{1.8}{141.56/35.78,156.42/35.61,133.21/33.7}
\node[ipel] at (134.52,25.41) {${\sf P}$};
\node[ipel] at (133.52,13.72) {${\sf L}$};
\node[ipel] at (155.14,12.68) {${\sf F}$};
\node[ipel] at (142.01,43.34) {${\sf S}_1$};
\node[ipel] at (161.58,38.85) {${\sf H}$};
\node[ipel] at (180.98,32.94) {$x$};
\node[ipel] at (7.29,27.34) {${\sf D}^*$};
\node[ipel] at (107.79,27.19) {${\sf D}^*$};
\draw[ipeheavier] (74.95,29.97)--(82.98,21.56);
\pwdisks{1.8}{74.04/30.23}
\node[pwpole] at (83.48,19.96) {};
\draw[ipeheavier] (174.34,30.31)--(185.79,29.83)--(183.48,20.59);
\node[pwpole] at (183.48,19.96) {};
\pwdisks{1.8}{174.04/30.23,185.71/30.07}}
\pwdeffig{IB22aiixx}{%
\useasboundingbox (0,0) rectangle (220.4,108.61);
\path[fill=pwDoor] (83.85,96.87)..controls(79.37,94.71)and(78.96,91.24)..(79.14,87.71)..controls(79.32,84.19)and(80.08,80.61)..(81.8,78.3)..controls(83.52,75.99)and(86.19,74.94)..(88.68,74.7)..controls(91.16,74.46)and(93.46,75.01)..(95.46,75.68)..controls(97.46,76.35)and(99.18,77.14)..(100.79,81.33)..controls(102.4,85.52)and(103.91,93.13)..(100.39,96.5)..controls(96.87,99.88)and(88.33,99.02)..(83.85,96.87)--cycle;
\path[fill=pwDoor] (195.85,96.87)..controls(191.37,94.71)and(190.96,91.24)..(191.14,87.71)..controls(191.32,84.19)and(192.08,80.61)..(193.8,78.3)..controls(195.52,75.99)and(198.19,74.94)..(200.68,74.7)..controls(203.16,74.46)and(205.46,75.01)..(207.46,75.68)..controls(209.46,76.35)and(211.18,77.14)..(212.79,81.33)..controls(214.4,85.52)and(215.91,93.13)..(212.39,96.5)..controls(208.87,99.88)and(200.33,99.02)..(195.85,96.87)--cycle;
\path[fill=pwDoor] (85.23,41.43)..controls(80.42,39.67)and(78.49,36.92)..(77.86,35.14)..controls(77.22,33.36)and(77.89,32.57)..(78.6,30.38)..controls(79.32,28.19)and(80.08,24.61)..(81.8,22.3)..controls(83.52,19.99)and(86.19,18.94)..(88.68,18.7)..controls(91.16,18.46)and(93.45,19.01)..(95.46,19.68)..controls(97.46,20.35)and(99.18,21.14)..(100.79,25.33)..controls(102.4,29.52)and(103.9,37.13)..(100.81,40.54)..controls(97.72,43.96)and(90.03,43.2)..(85.23,41.43)--cycle;
\path[fill=pwDoor] (197.15,40.73)..controls(192.28,38.98)and(190.21,36.24)..(189.58,34.47)..controls(188.95,32.69)and(189.75,31.87)..(190.53,29.68)..controls(191.31,27.48)and(192.08,23.9)..(193.8,21.59)..controls(195.52,19.28)and(198.19,18.24)..(200.67,17.99)..controls(203.16,17.75)and(205.45,18.3)..(207.46,18.97)..controls(209.46,19.64)and(211.18,20.43)..(212.79,24.62)..controls(214.4,28.81)and(215.9,36.42)..(212.81,39.83)..controls(209.72,43.25)and(202.03,42.49)..(197.15,40.73)--cycle;
\path[fill=pwDoorAny] (14.98,90.46)..controls(12.72,87.55)and(11.55,83.14)..(12.97,80.28)..controls(14.38,77.41)and(18.38,76.07)..(20.38,75.41)..controls(22.38,74.74)and(22.38,74.74)..(23.44,75.11)..controls(24.49,75.48)and(26.61,76.23)..(26.86,79.8)..controls(27.12,83.38)and(25.52,89.78)..(23.04,92.28)..controls(20.57,94.77)and(17.23,93.36)..(14.98,90.46)--cycle;
\path[fill=pwZone] (61.89,87.02)..controls(61.14,84.3)and(59.87,79.24)..(57.04,75.41)..controls(54.21,71.58)and(49.82,68.99)..(47.32,67.12)..controls(44.82,65.24)and(44.21,64.07)..(43.82,63.49)..controls(43.43,62.92)and(43.26,62.94)..(43.65,62.29)..controls(44.04,61.65)and(44.98,60.34)..(48.13,59.95)..controls(51.27,59.55)and(56.62,60.07)..(60.68,60.33)..controls(64.74,60.58)and(67.52,60.56)..(69.1,60.89)..controls(70.68,61.21)and(71.06,61.88)..(71.14,64.49)..controls(71.22,67.1)and(71.0,71.65)..(72.62,75.27)..controls(74.24,78.89)and(77.72,81.58)..(79.74,83.92)..controls(81.77,86.25)and(82.35,88.22)..(81.57,89.32)..controls(80.8,90.41)and(78.67,90.62)..(75.43,91.11)..controls(72.19,91.61)and(67.84,92.39)..(65.6,92.33)..controls(63.36,92.28)and(63.22,91.39)..(63.04,90.75)..controls(62.86,90.12)and(62.64,89.75)..(61.89,87.02)--cycle;
\path[fill=pwPencilFill] (33.18,77.59)..controls(36.11,79.13)and(37.57,81.33)..(38.13,83.57)..controls(38.69,85.81)and(38.33,88.1)..(38.22,89.44)..controls(38.11,90.78)and(38.25,91.18)..(39.8,91.53)..controls(41.34,91.88)and(44.3,92.17)..(45.96,91.95)..controls(47.63,91.74)and(48.0,91.01)..(48.28,88.38)..controls(48.57,85.74)and(48.76,81.2)..(44.27,78.53)..controls(39.79,75.87)and(30.62,75.09)..(26.05,74.69)..controls(21.48,74.29)and(21.5,74.27)..(23.69,74.71)..controls(25.89,75.14)and(30.26,76.04)..(33.18,77.59)--cycle;
\path[fill=pwSeq] (50.91,95.28)..controls(52.61,95.59)and(55.29,95.67)..(56.99,95.36)..controls(58.69,95.05)and(59.4,94.35)..(59.35,92.84)..controls(59.3,91.34)and(58.49,89.01)..(56.33,87.95)..controls(54.18,86.89)and(50.68,87.08)..(49.03,88.28)..controls(47.38,89.48)and(47.56,91.68)..(48.02,93.05)..controls(48.47,94.43)and(49.2,94.97)..(50.91,95.28)--cycle;
\path[fill=pwSeq] (32.84,91.07)..controls(34.52,91.34)and(35.11,90.42)..(35.86,88.99)..controls(36.61,87.56)and(37.51,85.62)..(36.84,84.04)..controls(36.18,82.45)and(33.94,81.21)..(31.81,81.91)..controls(29.68,82.6)and(27.66,85.23)..(28.03,87.28)..controls(28.4,89.33)and(31.16,90.8)..(32.84,91.07)--cycle;
\draw[ipeheavier] (21.41,74.84)..controls(33.49,98.56)and(81.49,94.56)..(89.49,74.56);
\path[fill=pwCrossFill] (43.9,64.95)..controls(44.32,66.5)and(45.14,69.67)..(46.52,72.85)..controls(47.9,76.03)and(49.86,79.21)..(52.57,82.18)..controls(55.29,85.14)and(58.76,87.88)..(60.53,89.29)..controls(62.3,90.71)and(62.36,90.79)..(62.44,90.84)..controls(62.52,90.89)and(62.61,90.92)..(61.82,88.84)..controls(61.02,86.77)and(59.33,82.6)..(57.59,79.87)..controls(55.85,77.13)and(54.06,75.83)..(51.69,73.35)..controls(49.33,70.87)and(46.38,67.2)..(44.92,65.34)..controls(43.46,63.47)and(43.48,63.4)..(43.9,64.95)--cycle;
\path[fill=pwLock] (62.65,90.75)..controls(58.11,96.91)and(59.46,99.32)..(61.15,100.21)..controls(62.85,101.1)and(64.88,100.47)..(65.35,99.08)..controls(65.83,97.7)and(64.76,95.55)..(62.91,91.14);
\path[fill=pwSeq] (31.86,71.23)..controls(33.62,70.51)and(34.32,70.06)..(36.04,69.21)..controls(37.75,68.36)and(40.49,67.11)..(41.95,65.36)..controls(43.41,63.61)and(43.61,61.35)..(39.99,61.29)..controls(36.37,61.23)and(28.94,63.37)..(25.72,65.84)..controls(22.5,68.32)and(23.49,71.13)..(25.4,72.04)..controls(27.3,72.95)and(30.11,71.95)..(31.86,71.23)--cycle;
\path[fill=pwSeq] (78.91,69.76)..controls(81.17,70.77)and(83.86,72.17)..(85.96,71.8)..controls(88.07,71.42)and(89.61,69.26)..(88.37,66.97)..controls(87.12,64.69)and(83.1,62.29)..(80.07,62.36)..controls(77.04,62.43)and(74.99,64.97)..(74.89,66.55)..controls(74.79,68.14)and(76.64,68.75)..(78.91,69.76)--cycle;
\draw[ipeheavier] (21.49,74.56)..controls(25.49,58.56)and(85.49,58.56)..(89.49,74.56);
\node[pwpole] at (21.72,74.74) {};
\node[ipel] at (9.41,66.84) {$p_{1}$};
\pwdisks{1.8}{70.83/63.69}
\node[ipel] at (21.87,59.2) {${\sf S}_1$};
\node[ipel] at (83.47,59.93) {${\sf S}$};
\pwdisks{1.8}{43.49/63.19}
\node[ipel] at (15.61,81.79) {${\sf D}$};
\node[ipel] at (92.24,68.93) {$p_{2}$};
\pwdisks{1.8}{27.15/82.15}
\node[ipel] at (25.83,91.59) {${\sf S}$};
\pwdisks{1.8}{47.45/90.75,62.31/90.58,39.1/88.66}
\node[ipel] at (40.41,80.38) {${\sf P}$};
\node[ipel] at (39.4,68.68) {${\sf L}$};
\node[ipel] at (61.03,67.65) {${\sf F}$};
\node[ipel] at (47.9,98.3) {${\sf S}_1$};
\node[ipel] at (67.47,93.81) {${\sf H}$};
\path[fill=pwLateral] (88.35,75.4)..controls(87.38,75.8)and(85.56,76.61)..(84.2,77.73)..controls(82.83,78.85)and(81.92,80.27)..(81.39,81.53)..controls(80.86,82.78)and(80.71,83.86)..(80.59,84.4)..controls(80.47,84.95)and(80.39,84.95)..(81.26,84.72)..controls(82.14,84.49)and(83.98,84.03)..(85.36,83.17)..controls(86.75,82.31)and(87.69,81.04)..(88.25,79.52)..controls(88.8,77.99)and(88.97,76.21)..(89.13,75.4)..controls(89.29,74.6)and(89.44,74.79)..(89.44,74.89)..controls(89.45,74.98)and(89.32,74.99)..(88.35,75.4)--cycle;
\node[pwpole] at (89.37,74.92) {};
\pwdisks{1.8}{79.93/85.2}
\node[ipel] at (90.13,79.36) {${\sf L}^*$};
\draw[ipeheavier] (80.7,84.41)..controls(84.2,81.21)and(86.62,78.59)..(87.97,76.55);
\path[fill=pwDoorAny] (126.98,90.46)..controls(124.72,87.55)and(123.55,83.14)..(124.97,80.28)..controls(126.38,77.41)and(130.38,76.07)..(132.38,75.41)..controls(134.38,74.74)and(134.38,74.74)..(135.44,75.11)..controls(136.49,75.48)and(138.61,76.23)..(138.86,79.8)..controls(139.12,83.38)and(137.52,89.78)..(135.04,92.28)..controls(132.57,94.77)and(129.23,93.36)..(126.98,90.46)--cycle;
\path[fill=pwZone] (173.89,87.02)..controls(173.14,84.3)and(171.87,79.24)..(169.04,75.41)..controls(166.21,71.58)and(161.82,68.99)..(159.32,67.12)..controls(156.82,65.24)and(156.21,64.07)..(155.82,63.49)..controls(155.43,62.92)and(155.26,62.94)..(155.65,62.29)..controls(156.04,61.65)and(156.98,60.34)..(160.13,59.95)..controls(163.27,59.55)and(168.62,60.07)..(172.68,60.33)..controls(176.74,60.58)and(179.52,60.56)..(181.1,60.89)..controls(182.68,61.21)and(183.06,61.88)..(183.14,64.49)..controls(183.22,67.1)and(183.0,71.65)..(184.62,75.27)..controls(186.24,78.89)and(189.72,81.58)..(191.74,83.92)..controls(193.77,86.25)and(194.35,88.22)..(193.57,89.32)..controls(192.8,90.41)and(190.67,90.62)..(187.43,91.11)..controls(184.19,91.61)and(179.84,92.39)..(177.6,92.33)..controls(175.36,92.28)and(175.22,91.39)..(175.04,90.75)..controls(174.86,90.12)and(174.64,89.75)..(173.89,87.02)--cycle;
\path[fill=pwPencilFill] (145.18,77.59)..controls(148.11,79.13)and(149.57,81.33)..(150.13,83.57)..controls(150.69,85.81)and(150.33,88.1)..(150.22,89.44)..controls(150.11,90.78)and(150.25,91.18)..(151.8,91.53)..controls(153.34,91.88)and(156.3,92.17)..(157.96,91.95)..controls(159.63,91.74)and(160.0,91.01)..(160.28,88.38)..controls(160.57,85.74)and(160.76,81.2)..(156.27,78.53)..controls(151.79,75.87)and(142.62,75.09)..(138.05,74.69)..controls(133.48,74.29)and(133.5,74.27)..(135.69,74.71)..controls(137.89,75.14)and(142.26,76.04)..(145.18,77.59)--cycle;
\path[fill=pwSeq] (162.91,95.28)..controls(164.61,95.59)and(167.29,95.67)..(168.99,95.36)..controls(170.69,95.05)and(171.4,94.35)..(171.35,92.84)..controls(171.3,91.34)and(170.49,89.01)..(168.33,87.95)..controls(166.18,86.89)and(162.68,87.08)..(161.03,88.28)..controls(159.38,89.48)and(159.56,91.68)..(160.02,93.05)..controls(160.47,94.43)and(161.2,94.97)..(162.91,95.28)--cycle;
\path[fill=pwSeq] (144.84,91.07)..controls(146.52,91.34)and(147.11,90.42)..(147.86,88.99)..controls(148.61,87.56)and(149.51,85.62)..(148.84,84.04)..controls(148.18,82.45)and(145.94,81.21)..(143.81,81.91)..controls(141.68,82.6)and(139.66,85.23)..(140.03,87.28)..controls(140.4,89.33)and(143.16,90.8)..(144.84,91.07)--cycle;
\draw[ipeheavier] (133.41,74.84)..controls(145.49,98.56)and(193.49,94.56)..(201.49,74.56);
\path[fill=pwCrossFill] (155.9,64.95)..controls(156.32,66.5)and(157.14,69.67)..(158.52,72.85)..controls(159.9,76.03)and(161.86,79.21)..(164.57,82.18)..controls(167.29,85.14)and(170.76,87.88)..(172.53,89.29)..controls(174.3,90.71)and(174.36,90.79)..(174.44,90.84)..controls(174.52,90.89)and(174.61,90.92)..(173.82,88.84)..controls(173.02,86.77)and(171.33,82.6)..(169.59,79.87)..controls(167.85,77.13)and(166.06,75.83)..(163.69,73.35)..controls(161.33,70.87)and(158.38,67.2)..(156.92,65.34)..controls(155.46,63.47)and(155.48,63.4)..(155.9,64.95)--cycle;
\path[fill=pwLock] (174.65,90.75)..controls(170.11,96.91)and(171.46,99.32)..(173.15,100.21)..controls(174.85,101.1)and(176.88,100.47)..(177.35,99.08)..controls(177.83,97.7)and(176.76,95.55)..(174.91,91.14);
\path[fill=pwSeq] (143.86,71.23)..controls(145.62,70.51)and(146.32,70.06)..(148.04,69.21)..controls(149.75,68.36)and(152.49,67.11)..(153.95,65.36)..controls(155.41,63.61)and(155.61,61.35)..(151.99,61.29)..controls(148.37,61.23)and(140.94,63.37)..(137.72,65.84)..controls(134.5,68.32)and(135.49,71.13)..(137.4,72.04)..controls(139.3,72.95)and(142.11,71.95)..(143.86,71.23)--cycle;
\path[fill=pwSeq] (190.91,69.76)..controls(193.17,70.77)and(195.86,72.17)..(197.96,71.8)..controls(200.07,71.42)and(201.61,69.26)..(200.37,66.97)..controls(199.12,64.69)and(195.1,62.29)..(192.07,62.36)..controls(189.04,62.43)and(186.99,64.97)..(186.89,66.55)..controls(186.79,68.14)and(188.64,68.75)..(190.91,69.76)--cycle;
\draw[ipeheavier] (133.49,74.56)..controls(137.49,58.56)and(197.49,58.56)..(201.49,74.56);
\node[pwpole] at (133.72,74.74) {};
\node[ipel] at (121.41,66.84) {$p_{1}$};
\pwdisks{1.8}{182.83/63.69}
\node[ipel] at (133.87,59.2) {${\sf S}_1$};
\node[ipel] at (195.47,59.93) {${\sf S}$};
\pwdisks{1.8}{155.49/63.19}
\node[ipel] at (127.61,81.79) {${\sf D}$};
\node[ipel] at (204.24,68.93) {$p_{2}$};
\pwdisks{1.8}{139.15/82.15}
\node[ipel] at (137.83,91.59) {${\sf S}$};
\pwdisks{1.8}{159.45/90.75,174.31/90.58,151.1/88.66}
\node[ipel] at (152.41,80.38) {${\sf P}$};
\node[ipel] at (151.4,68.68) {${\sf L}$};
\node[ipel] at (173.03,67.65) {${\sf F}$};
\node[ipel] at (159.9,98.3) {${\sf S}_1$};
\node[ipel] at (179.47,93.81) {${\sf H}$};
\path[fill=pwLateral] (200.35,75.4)..controls(199.38,75.8)and(197.56,76.61)..(196.2,77.73)..controls(194.83,78.85)and(193.92,80.27)..(193.39,81.53)..controls(192.86,82.78)and(192.71,83.86)..(192.59,84.4)..controls(192.47,84.95)and(192.39,84.95)..(193.26,84.72)..controls(194.14,84.49)and(195.98,84.03)..(197.36,83.17)..controls(198.75,82.31)and(199.69,81.04)..(200.25,79.52)..controls(200.8,77.99)and(200.97,76.21)..(201.13,75.4)..controls(201.29,74.6)and(201.44,74.79)..(201.44,74.89)..controls(201.45,74.98)and(201.32,74.99)..(200.35,75.4)--cycle;
\node[pwpole] at (201.37,74.92) {};
\pwdisks{1.8}{191.93/85.2}
\node[ipel] at (202.13,79.36) {${\sf L}^*$};
\draw[ipeheavier] (192.7,84.41)..controls(196.2,81.21)and(198.62,78.59)..(199.97,76.55);
\draw[ipeheavier] (195.01,89.02)--(192.03,85.23);
\path[fill=pwCat] (195.04,88.78)--(196.11,95.99)--(202.25,97.34)--(202.27,91.75)--cycle;
\pwdisks{1.8}{195.14/89.0}
\node[ipel] at (203.52,89.94) {${\sf R}_{1}$};
\path[fill=pwDoorAny] (14.98,34.46)..controls(12.72,31.55)and(11.55,27.14)..(12.97,24.28)..controls(14.38,21.41)and(18.38,20.07)..(20.38,19.41)..controls(22.38,18.74)and(22.38,18.74)..(23.44,19.11)..controls(24.49,19.48)and(26.61,20.23)..(26.86,23.8)..controls(27.12,27.38)and(25.52,33.78)..(23.04,36.28)..controls(20.57,38.77)and(17.23,37.36)..(14.98,34.46)--cycle;
\path[fill=pwZone] (61.89,31.02)..controls(61.14,28.3)and(59.87,23.24)..(57.04,19.41)..controls(54.21,15.58)and(49.82,12.99)..(47.32,11.12)..controls(44.82,9.24)and(44.21,8.07)..(43.82,7.49)..controls(43.43,6.92)and(43.26,6.94)..(43.65,6.29)..controls(44.04,5.65)and(44.98,4.34)..(48.13,3.95)..controls(51.27,3.55)and(56.62,4.07)..(60.68,4.33)..controls(64.74,4.58)and(67.52,4.56)..(69.1,4.89)..controls(70.68,5.21)and(71.06,5.88)..(71.14,8.49)..controls(71.22,11.1)and(71.0,15.65)..(72.62,19.27)..controls(74.24,22.89)and(77.72,25.58)..(79.24,28.21)..controls(80.77,30.83)and(80.34,33.39)..(77.39,34.87)..controls(74.44,36.36)and(68.97,36.76)..(66.16,36.52)..controls(63.36,36.28)and(63.22,35.39)..(63.04,34.75)..controls(62.86,34.12)and(62.64,33.75)..(61.89,31.02)--cycle;
\path[fill=pwPencilFill] (33.18,21.59)..controls(36.11,23.13)and(37.57,25.33)..(38.13,27.57)..controls(38.69,29.81)and(38.33,32.1)..(38.22,33.44)..controls(38.11,34.78)and(38.25,35.18)..(39.8,35.53)..controls(41.34,35.88)and(44.3,36.17)..(45.96,35.95)..controls(47.63,35.74)and(48.0,35.01)..(48.28,32.38)..controls(48.57,29.74)and(48.76,25.2)..(44.27,22.53)..controls(39.79,19.87)and(30.62,19.09)..(26.05,18.69)..controls(21.48,18.29)and(21.5,18.27)..(23.69,18.71)..controls(25.89,19.14)and(30.26,20.04)..(33.18,21.59)--cycle;
\path[fill=pwSeq] (50.91,39.28)..controls(52.61,39.59)and(55.29,39.67)..(56.99,39.36)..controls(58.69,39.05)and(59.4,38.35)..(59.35,36.84)..controls(59.3,35.34)and(58.49,33.01)..(56.33,31.95)..controls(54.18,30.89)and(50.68,31.08)..(49.03,32.28)..controls(47.38,33.48)and(47.56,35.68)..(48.02,37.05)..controls(48.47,38.43)and(49.2,38.97)..(50.91,39.28)--cycle;
\path[fill=pwSeq] (32.84,35.07)..controls(34.52,35.34)and(35.11,34.42)..(35.86,32.99)..controls(36.61,31.56)and(37.51,29.62)..(36.84,28.04)..controls(36.18,26.45)and(33.94,25.21)..(31.81,25.91)..controls(29.68,26.6)and(27.66,29.23)..(28.03,31.28)..controls(28.4,33.33)and(31.16,34.8)..(32.84,35.07)--cycle;
\draw[ipeheavier] (21.41,18.84)..controls(33.86,36.43)and(53.32,39.74)..(79.79,28.77);
\path[fill=pwCrossFill] (43.9,8.95)..controls(44.32,10.5)and(45.14,13.67)..(46.52,16.85)..controls(47.9,20.03)and(49.86,23.21)..(52.57,26.18)..controls(55.29,29.14)and(58.76,31.88)..(60.53,33.29)..controls(62.3,34.71)and(62.36,34.79)..(62.44,34.84)..controls(62.52,34.89)and(62.61,34.92)..(61.82,32.84)..controls(61.02,30.77)and(59.33,26.6)..(57.59,23.87)..controls(55.85,21.13)and(54.06,19.83)..(51.69,17.35)..controls(49.33,14.87)and(46.38,11.2)..(44.92,9.34)..controls(43.46,7.47)and(43.48,7.4)..(43.9,8.95)--cycle;
\path[fill=pwLock] (62.65,34.75)..controls(58.11,40.91)and(59.46,43.32)..(61.15,44.21)..controls(62.85,45.1)and(64.88,44.47)..(65.35,43.08)..controls(65.83,41.7)and(64.76,39.55)..(62.91,35.14);
\path[fill=pwSeq] (31.86,15.23)..controls(33.62,14.51)and(34.32,14.06)..(36.04,13.21)..controls(37.75,12.36)and(40.49,11.11)..(41.95,9.36)..controls(43.41,7.61)and(43.61,5.35)..(39.99,5.29)..controls(36.37,5.23)and(28.94,7.37)..(25.72,9.84)..controls(22.5,12.32)and(23.49,15.13)..(25.4,16.04)..controls(27.3,16.95)and(30.11,15.95)..(31.86,15.23)--cycle;
\path[fill=pwSeq] (78.91,13.76)..controls(81.17,14.77)and(83.85,16.17)..(85.96,15.8)..controls(88.07,15.42)and(89.61,13.26)..(88.37,10.97)..controls(87.12,8.69)and(83.1,6.29)..(80.07,6.36)..controls(77.04,6.43)and(74.99,8.97)..(74.89,10.55)..controls(74.79,12.14)and(76.64,12.75)..(78.91,13.76)--cycle;
\draw[ipeheavier] (21.49,18.56)..controls(25.49,2.56)and(85.49,2.56)..(89.49,18.56);
\node[pwpole] at (21.72,18.74) {};
\node[ipel] at (9.41,10.84) {$p_{1}$};
\pwdisks{1.8}{70.83/7.69}
\node[ipel] at (21.87,3.2) {${\sf S}_1$};
\node[ipel] at (83.47,3.93) {${\sf S}$};
\pwdisks{1.8}{43.49/7.19}
\node[ipel] at (15.61,25.79) {${\sf D}$};
\node[ipel] at (92.24,12.93) {$p_{2}$};
\pwdisks{1.8}{27.15/26.15}
\node[ipel] at (25.83,35.59) {${\sf S}$};
\pwdisks{1.8}{47.45/34.75,62.31/34.58,39.1/32.66}
\node[ipel] at (40.41,24.38) {${\sf P}$};
\node[ipel] at (39.4,12.68) {${\sf L}$};
\node[ipel] at (61.03,11.65) {${\sf F}$};
\node[ipel] at (47.9,42.3) {${\sf S}_1$};
\node[ipel] at (67.47,37.81) {${\sf H}$};
\pwdisks{1.8}{79.93/29.2}
\path[fill=pwCat] (83.04,32.78)--(84.11,39.99)--(90.25,41.34)--(90.27,35.75)--cycle;
\pwdisks{1.8}{83.14/33.0}
\node[ipel] at (91.52,33.94) {${\sf R}_{1}$};
\draw[ipeheavier] (80.28,29.23)--(89.15,18.87);
\node[pwpole] at (89.37,18.92) {};
\draw[ipeheavier] (83.01,33.02)--(80.03,29.23);
\path[fill=pwDoorAny] (126.97,33.75)..controls(124.72,30.84)and(123.55,26.44)..(124.96,23.57)..controls(126.38,20.7)and(130.38,19.36)..(132.38,18.7)..controls(134.38,18.03)and(134.38,18.03)..(135.43,18.4)..controls(136.49,18.78)and(138.6,19.52)..(138.86,23.09)..controls(139.11,26.67)and(137.51,33.07)..(135.04,35.57)..controls(132.57,38.06)and(129.23,36.65)..(126.97,33.75)--cycle;
\path[fill=pwZone] (173.88,30.31)..controls(173.14,27.59)and(171.86,22.53)..(169.03,18.7)..controls(166.2,14.87)and(161.82,12.28)..(159.32,10.41)..controls(156.82,8.53)and(156.2,7.36)..(155.82,6.78)..controls(155.43,6.21)and(155.26,6.23)..(155.65,5.58)..controls(156.04,4.94)and(156.98,3.63)..(160.13,3.24)..controls(163.27,2.84)and(168.62,3.36)..(172.68,3.62)..controls(176.74,3.87)and(179.51,3.86)..(181.09,4.18)..controls(182.67,4.51)and(183.06,5.17)..(183.14,7.78)..controls(183.22,10.39)and(182.99,14.94)..(184.62,18.56)..controls(186.24,22.18)and(189.72,24.87)..(191.34,27.05)..controls(192.97,29.22)and(192.75,30.88)..(192.46,31.93)..controls(192.18,32.99)and(191.82,33.45)..(191.06,33.59)..controls(190.3,33.73)and(189.12,33.55)..(186.46,33.98)..controls(183.8,34.4)and(179.65,35.43)..(177.5,35.5)..controls(175.35,35.57)and(175.22,34.68)..(175.04,34.05)..controls(174.86,33.41)and(174.63,33.04)..(173.88,30.31)--cycle;
\path[fill=pwPencilFill] (145.18,20.88)..controls(148.1,22.42)and(149.57,24.62)..(150.13,26.86)..controls(150.68,29.1)and(150.33,31.39)..(150.22,32.73)..controls(150.11,34.08)and(150.25,34.47)..(151.79,34.82)..controls(153.34,35.17)and(156.29,35.46)..(157.96,35.24)..controls(159.62,35.03)and(160.0,34.3)..(160.28,31.67)..controls(160.56,29.03)and(160.76,24.49)..(156.27,21.83)..controls(151.78,19.16)and(142.62,18.38)..(138.05,17.98)..controls(133.47,17.58)and(133.49,17.56)..(135.69,18.0)..controls(137.89,18.43)and(142.26,19.33)..(145.18,20.88)--cycle;
\path[fill=pwSeq] (162.9,38.57)..controls(164.61,38.88)and(167.29,38.96)..(168.98,38.65)..controls(170.68,38.34)and(171.4,37.64)..(171.35,36.14)..controls(171.3,34.63)and(170.48,32.3)..(168.33,31.24)..controls(166.17,30.18)and(162.68,30.38)..(161.03,31.57)..controls(159.37,32.77)and(159.56,34.97)..(160.01,36.35)..controls(160.47,37.72)and(161.2,38.26)..(162.9,38.57)--cycle;
\path[fill=pwSeq] (144.84,34.36)..controls(146.52,34.64)and(147.11,33.71)..(147.85,32.28)..controls(148.6,30.85)and(149.51,28.91)..(148.84,27.33)..controls(148.17,25.74)and(145.93,24.51)..(143.8,25.2)..controls(141.67,25.89)and(139.65,28.52)..(140.03,30.57)..controls(140.4,32.62)and(143.16,34.09)..(144.84,34.36)--cycle;
\draw[ipeheavier] (133.41,18.13)..controls(145.86,35.72)and(165.32,39.03)..(191.79,28.06);
\path[fill=pwCrossFill] (155.9,8.24)..controls(156.32,9.79)and(157.13,12.96)..(158.52,16.14)..controls(159.9,19.32)and(161.85,22.5)..(164.57,25.47)..controls(167.28,28.43)and(170.76,31.17)..(172.53,32.59)..controls(174.29,34.0)and(174.36,34.08)..(174.44,34.13)..controls(174.51,34.18)and(174.61,34.21)..(173.81,32.13)..controls(173.02,30.06)and(171.33,25.9)..(169.59,23.16)..controls(167.85,20.43)and(166.06,19.12)..(163.69,16.64)..controls(161.32,14.16)and(158.38,10.5)..(156.92,8.63)..controls(155.45,6.76)and(155.48,6.69)..(155.9,8.24)--cycle;
\path[fill=pwLock] (174.64,34.04)..controls(170.11,40.2)and(171.46,42.61)..(173.15,43.5)..controls(174.84,44.39)and(176.87,43.76)..(177.35,42.38)..controls(177.83,40.99)and(176.75,38.84)..(174.9,34.43);
\path[fill=pwSeq] (143.86,14.52)..controls(145.62,13.8)and(146.32,13.35)..(148.03,12.5)..controls(149.75,11.65)and(152.48,10.4)..(153.95,8.65)..controls(155.41,6.9)and(155.6,4.64)..(151.99,4.58)..controls(148.37,4.52)and(140.94,6.66)..(137.72,9.13)..controls(134.5,11.61)and(135.49,14.42)..(137.39,15.33)..controls(139.29,16.24)and(142.11,15.25)..(143.86,14.52)--cycle;
\path[fill=pwSeq] (190.9,13.05)..controls(193.17,14.06)and(195.85,15.46)..(197.96,15.09)..controls(200.07,14.71)and(201.6,12.55)..(200.36,10.27)..controls(199.12,7.98)and(195.1,5.58)..(192.07,5.65)..controls(189.03,5.72)and(186.99,8.26)..(186.89,9.85)..controls(186.79,11.43)and(188.64,12.04)..(190.9,13.05)--cycle;
\draw[ipeheavier] (133.49,17.85)..controls(137.49,1.85)and(197.49,1.85)..(201.49,17.85);
\node[pwpole] at (133.71,18.03) {};
\node[ipel] at (121.41,10.13) {$p_{1}$};
\pwdisks{1.8}{182.83/6.98}
\node[ipel] at (133.86,2.49) {${\sf S}_1$};
\node[ipel] at (195.47,3.22) {${\sf S}$};
\pwdisks{1.8}{155.48/6.48}
\node[ipel] at (127.6,25.08) {${\sf D}$};
\node[ipel] at (204.24,12.22) {$p_{2}$};
\pwdisks{1.8}{139.14/25.44}
\node[ipel] at (137.83,34.88) {${\sf S}$};
\pwdisks{1.8}{159.45/34.04,174.3/33.87,151.09/31.95}
\node[ipel] at (152.41,23.67) {${\sf P}$};
\node[ipel] at (151.4,11.97) {${\sf L}$};
\node[ipel] at (173.03,10.94) {${\sf F}$};
\node[ipel] at (159.89,41.59) {${\sf S}_1$};
\node[ipel] at (179.47,37.1) {${\sf H}$};
\node[ipel] at (203.52,33.24) {${\sf R}_{1}$};
\pwdisks{1.8}{191.92/28.49}
\path[fill=pwCat] (195.03,32.07)--(196.11,39.28)--(202.25,40.64)--(202.27,35.04)--cycle;
\pwdisks{1.8}{195.14/32.29}
\draw[ipeheavier] (192.28,28.52)--(202.7,27.64)--(201.14,18.16);
\node[pwpole] at (201.37,18.21) {};
\pwdisks{1.8}{202.55/27.47}
\node[ipel] at (205.68,24.31) {$x$};
\draw[ipeheavier] (195.36,32.67)--(192.38,28.88);}
\pwdeffig{IB22aix}{%
\useasboundingbox (0,0) rectangle (209.43,52.4);
\path[fill=pwLock] (79.63,27.43)..controls(75.1,33.59)and(76.45,36)..(78.14,36.89)..controls(79.83,37.78)and(81.86,37.15)..(82.34,35.77)..controls(82.82,34.38)and(81.74,32.23)..(79.89,27.82);
\path[fill=pwSeq] (46.3,40.49)..controls(48.07,40.69)and(50.55,40.72)..(52.1,40.6)..controls(53.65,40.48)and(54.26,40.2)..(54.49,39.02)..controls(54.73,37.83)and(54.59,35.74)..(52.43,34.57)..controls(50.26,33.41)and(46.08,33.16)..(44.08,34.14)..controls(42.08,35.12)and(42.27,37.32)..(42.88,38.61)..controls(43.49,39.9)and(44.54,40.28)..(46.3,40.49)--cycle;
\path[fill=pwCrossFill] (38.61,10.59)..controls(39.02,12.14)and(39.84,15.31)..(41.23,18.49)..controls(42.61,21.67)and(44.56,24.85)..(47.28,27.82)..controls(49.99,30.78)and(53.47,33.52)..(55.24,34.93)..controls(57,36.35)and(57.07,36.43)..(57.14,36.48)..controls(57.22,36.53)and(57.32,36.56)..(56.52,34.48)..controls(55.73,32.41)and(54.04,28.24)..(52.3,25.51)..controls(50.56,22.77)and(48.77,21.47)..(46.4,18.99)..controls(44.03,16.51)and(41.09,12.84)..(39.62,10.98)..controls(38.16,9.11)and(38.19,9.04)..(38.61,10.59)--cycle;
\path[fill=pwLock] (57.35,36.39)..controls(52.82,42.55)and(54.17,44.96)..(55.86,45.85)..controls(57.55,46.74)and(59.58,46.11)..(60.06,44.72)..controls(60.54,43.34)and(59.46,41.19)..(57.61,36.78);
\path[fill=pwSeq] (27.55,36.71)..controls(29.22,36.98)and(29.82,36.06)..(30.56,34.63)..controls(31.31,33.2)and(32.22,31.26)..(31.55,29.68)..controls(30.88,28.09)and(28.64,26.85)..(26.51,27.55)..controls(24.38,28.24)and(22.36,30.87)..(22.74,32.92)..controls(23.11,34.97)and(25.87,36.44)..(27.55,36.71)--cycle;
\path[fill=pwPencilFill] (27.89,23.22)..controls(30.81,24.77)and(32.28,26.97)..(32.84,29.21)..controls(33.39,31.45)and(33.04,33.74)..(32.93,35.08)..controls(32.82,36.42)and(32.96,36.82)..(34.5,37.17)..controls(36.05,37.52)and(39,37.81)..(40.67,37.59)..controls(42.33,37.38)and(42.7,36.65)..(42.99,34.01)..controls(43.27,31.38)and(43.46,26.84)..(38.98,24.17)..controls(34.49,21.51)and(25.33,20.73)..(20.76,20.33)..controls(16.18,19.93)and(16.2,19.91)..(18.4,20.35)..controls(20.59,20.78)and(24.97,21.68)..(27.89,23.22)--cycle;
\path[fill=pwDoor] (5.67,38.76)..controls(3.41,35.85)and(4.25,30.12)..(6.67,26.58)..controls(9.09,23.05)and(13.09,21.71)..(15.09,21.05)..controls(17.09,20.38)and(17.09,20.38)..(18.14,20.75)..controls(19.2,21.12)and(21.31,21.87)..(21.57,25.44)..controls(21.82,29.02)and(20.22,35.42)..(16.75,38.58)..controls(13.27,41.74)and(7.92,41.66)..(5.67,38.76)--cycle;
\path[fill=pwZone] (56.59,32.66)..controls(55.84,29.94)and(54.57,24.88)..(51.74,21.05)..controls(48.91,17.22)and(44.53,14.63)..(42.03,12.76)..controls(39.53,10.88)and(38.91,9.71)..(38.52,9.13)..controls(38.13,8.56)and(37.97,8.58)..(38.36,7.93)..controls(38.75,7.29)and(39.69,5.98)..(42.84,5.59)..controls(45.98,5.19)and(51.33,5.71)..(55.39,5.97)..controls(59.45,6.22)and(62.22,6.2)..(63.8,6.53)..controls(65.38,6.85)and(65.77,7.52)..(65.85,10.13)..controls(65.93,12.74)and(65.7,17.29)..(65.83,21.59)..controls(65.95,25.88)and(66.43,29.93)..(66.78,32.36)..controls(67.13,34.79)and(67.34,35.6)..(65.89,36.41)..controls(64.44,37.22)and(61.32,38.01)..(59.69,37.97)..controls(58.06,37.92)and(57.93,37.03)..(57.75,36.39)..controls(57.56,35.76)and(57.34,35.38)..(56.59,32.66)--cycle;
\path[fill=pwSeq] (26.57,16.87)..controls(28.33,16.15)and(29.03,15.7)..(30.74,14.85)..controls(32.46,14)and(35.19,12.75)..(36.66,11)..controls(38.12,9.25)and(38.31,6.99)..(34.69,6.93)..controls(31.08,6.87)and(23.65,9.01)..(20.43,11.48)..controls(17.21,13.96)and(18.2,16.77)..(20.1,17.68)..controls(22,18.59)and(24.81,17.59)..(26.57,16.87)--cycle;
\path[fill=pwSeq] (73.61,15.4)..controls(75.88,16.41)and(78.56,17.81)..(80.67,17.43)..controls(82.78,17.06)and(84.31,14.9)..(83.07,12.61)..controls(81.83,10.33)and(77.81,7.93)..(74.78,8)..controls(71.74,8.07)and(69.7,10.61)..(69.6,12.19)..controls(69.5,13.77)and(71.35,14.39)..(73.61,15.4)--cycle;
\draw[ipeheavier] (16.2,20.2)..controls(20.2,4.2)and(80.2,4.2)..(84.2,20.2);
\draw[ipeheavier] (16.12,20.48)..controls(28.2,44.2)and(76.2,40.2)..(84.2,20.2);
\node[pwpole] at (16.42,20.38) {};
\node[pwpole] at (84.07,20.56) {};
\node[ipel] at (4.12,12.48) {$p_{1}$};
\pwdisks{1.8}{65.54/9.33}
\node[ipel] at (16.57,4.84) {${\sf S}_1$};
\node[ipel] at (78.18,5.57) {${\sf S}$};
\pwdisks{1.8}{38.19/8.83}
\node[ipel] at (86.95,14.57) {$p_{2}$};
\pwdisks{1.8}{21.85/27.79}
\node[ipel] at (20.54,37.23) {${\sf S}$};
\pwdisks{1.8}{42.15/36.39,57.01/36.22,67.14/34.01,33.8/34.3}
\node[ipel] at (35.12,26.02) {${\sf P}$};
\node[ipel] at (34.11,14.32) {${\sf L}$};
\node[ipel] at (55.74,13.29) {${\sf F}$};
\node[ipel] at (61.45,41.36) {${\sf H}$};
\node[ipel] at (6.71,28.31) {${\sf D}^*$};
\node[ipel] at (42.35,43.31) {${\sf S}_1$};
\pwdisks{1.8}{79.43/27.01}
\path[fill=pwSeq] (188.38,33.66)..controls(191.36,32.5)and(195.87,29.87)..(196.38,27.45)..controls(196.9,25.02)and(193.42,22.81)..(189.95,22.99)..controls(186.49,23.16)and(183.03,25.73)..(181.79,28)..controls(180.54,30.27)and(181.51,32.23)..(182.72,33.37)..controls(183.93,34.5)and(185.4,34.82)..(188.38,33.66)--cycle;
\path[fill=pwSeq] (158.3,40.49)..controls(160.07,40.69)and(162.55,40.72)..(164.1,40.6)..controls(165.65,40.48)and(166.26,40.2)..(166.49,39.02)..controls(166.73,37.83)and(166.59,35.74)..(164.43,34.57)..controls(162.26,33.41)and(158.08,33.16)..(156.08,34.14)..controls(154.08,35.12)and(154.27,37.32)..(154.88,38.61)..controls(155.49,39.9)and(156.54,40.28)..(158.3,40.49)--cycle;
\path[fill=pwCrossFill] (150.61,10.59)..controls(151.02,12.14)and(151.84,15.31)..(153.23,18.49)..controls(154.61,21.67)and(156.56,24.85)..(159.28,27.82)..controls(161.99,30.78)and(165.47,33.52)..(167.24,34.93)..controls(169,36.35)and(169.07,36.43)..(169.14,36.48)..controls(169.22,36.53)and(169.32,36.56)..(168.52,34.48)..controls(167.73,32.41)and(166.04,28.24)..(164.3,25.51)..controls(162.56,22.77)and(160.77,21.47)..(158.4,18.99)..controls(156.03,16.51)and(153.09,12.84)..(151.62,10.98)..controls(150.16,9.11)and(150.19,9.04)..(150.61,10.59)--cycle;
\path[fill=pwLock] (169.35,36.39)..controls(164.82,42.55)and(166.17,44.96)..(167.86,45.85)..controls(169.55,46.74)and(171.58,46.11)..(172.06,44.72)..controls(172.54,43.34)and(171.46,41.19)..(169.61,36.78);
\path[fill=pwSeq] (139.55,36.71)..controls(141.22,36.98)and(141.82,36.06)..(142.56,34.63)..controls(143.31,33.2)and(144.22,31.26)..(143.55,29.68)..controls(142.88,28.09)and(140.64,26.85)..(138.51,27.55)..controls(136.38,28.24)and(134.36,30.87)..(134.74,32.92)..controls(135.11,34.97)and(137.87,36.44)..(139.55,36.71)--cycle;
\path[fill=pwPencilFill] (139.89,23.22)..controls(142.81,24.77)and(144.28,26.97)..(144.84,29.21)..controls(145.39,31.45)and(145.04,33.74)..(144.93,35.08)..controls(144.82,36.42)and(144.96,36.82)..(146.5,37.17)..controls(148.05,37.52)and(151,37.81)..(152.67,37.59)..controls(154.33,37.38)and(154.7,36.65)..(154.99,34.01)..controls(155.27,31.38)and(155.46,26.84)..(150.98,24.17)..controls(146.49,21.51)and(137.33,20.73)..(132.76,20.33)..controls(128.18,19.93)and(128.2,19.91)..(130.4,20.35)..controls(132.59,20.78)and(136.97,21.68)..(139.89,23.22)--cycle;
\path[fill=pwDoor] (117.67,38.76)..controls(115.41,35.85)and(116.25,30.12)..(118.67,26.58)..controls(121.09,23.05)and(125.09,21.71)..(127.09,21.05)..controls(129.09,20.38)and(129.09,20.38)..(130.14,20.75)..controls(131.2,21.12)and(133.31,21.87)..(133.57,25.44)..controls(133.82,29.02)and(132.22,35.42)..(128.75,38.58)..controls(125.27,41.74)and(119.92,41.66)..(117.67,38.76)--cycle;
\path[fill=pwZone] (168.59,32.66)..controls(167.84,29.94)and(166.57,24.88)..(163.74,21.05)..controls(160.91,17.22)and(156.53,14.63)..(154.03,12.76)..controls(151.53,10.88)and(150.91,9.71)..(150.52,9.13)..controls(150.13,8.56)and(149.97,8.58)..(150.36,7.93)..controls(150.75,7.29)and(151.69,5.98)..(154.84,5.59)..controls(157.98,5.19)and(163.33,5.71)..(167.39,5.97)..controls(171.45,6.22)and(174.22,6.2)..(175.8,6.53)..controls(177.38,6.85)and(177.77,7.52)..(177.85,10.13)..controls(177.93,12.74)and(177.7,17.29)..(177.83,21.59)..controls(177.95,25.88)and(178.43,29.93)..(178.78,32.36)..controls(179.13,34.79)and(179.34,35.6)..(177.89,36.41)..controls(176.44,37.22)and(173.32,38.01)..(171.69,37.97)..controls(170.06,37.92)and(169.93,37.03)..(169.75,36.39)..controls(169.56,35.76)and(169.34,35.38)..(168.59,32.66)--cycle;
\path[fill=pwSeq] (138.57,16.87)..controls(140.33,16.15)and(141.03,15.7)..(142.74,14.85)..controls(144.46,14)and(147.19,12.75)..(148.66,11)..controls(150.12,9.25)and(150.31,6.99)..(146.69,6.93)..controls(143.08,6.87)and(135.65,9.01)..(132.43,11.48)..controls(129.21,13.96)and(130.2,16.77)..(132.1,17.68)..controls(134,18.59)and(136.81,17.59)..(138.57,16.87)--cycle;
\path[fill=pwSeq] (185.61,15.4)..controls(187.88,16.41)and(190.56,17.81)..(192.67,17.43)..controls(194.78,17.06)and(196.31,14.9)..(195.07,12.61)..controls(193.83,10.33)and(189.81,7.93)..(186.78,8)..controls(183.74,8.07)and(181.7,10.61)..(181.6,12.19)..controls(181.5,13.77)and(183.35,14.39)..(185.61,15.4)--cycle;
\draw[ipeheavier] (128.2,20.2)..controls(132.2,4.2)and(192.2,4.2)..(196.2,20.2);
\draw[ipeheavier] (128.12,20.48)..controls(140.2,44.2)and(188.2,40.2)..(196.2,20.2);
\node[pwpole] at (128.42,20.38) {};
\node[pwpole] at (196.07,20.56) {};
\node[ipel] at (116.12,12.48) {$p_{1}$};
\pwdisks{1.8}{177.54/9.33}
\node[ipel] at (128.57,4.84) {${\sf S}_1$};
\node[ipel] at (190.18,5.57) {${\sf S}$};
\pwdisks{1.8}{150.19/8.83}
\node[ipel] at (198.95,14.57) {$p_{2}$};
\pwdisks{1.8}{133.85/27.79}
\node[ipel] at (132.54,37.23) {${\sf S}$};
\pwdisks{1.8}{154.15/36.39,169.01/36.22,179.14/34.01,145.8/34.3}
\node[ipel] at (147.12,26.02) {${\sf P}$};
\node[ipel] at (146.11,14.32) {${\sf L}$};
\node[ipel] at (167.74,13.29) {${\sf F}$};
\node[ipel] at (173.45,41.36) {${\sf H}$};
\node[ipel] at (118.71,28.31) {${\sf D}^*$};
\node[ipel] at (154.35,43.31) {${\sf S}_1$};
\pwdisks{1.8}{191.43/27.01}
\node[ipel] at (84.87,32.7) {${\sf H}_1$};
\pwdisks{1.8}{186.04/30.94}
\node[ipel] at (191.71,34.16) {${\sf S}_2$};}
\pwdeffig{IB22aixx}{%
\useasboundingbox (0,0) rectangle (112.85,49.9);
\path[fill=pwDoorAny] (7.19,35.48)..controls(4.94,32.57)and(5.24,27.49)..(7.39,24.29)..controls(9.55,21.08)and(13.55,19.75)..(15.55,19.08)..controls(17.55,18.42)and(17.55,18.42)..(18.6,18.79)..controls(19.66,19.16)and(21.77,19.91)..(22.03,23.48)..controls(22.28,27.05)and(20.68,33.46)..(17.47,36.29)..controls(14.26,39.12)and(9.45,38.38)..(7.19,35.48)--cycle;
\path[fill=pwZone] (57.05,30.7)..controls(56.3,27.98)and(55.03,22.91)..(52.2,19.09)..controls(49.37,15.26)and(44.99,12.67)..(42.49,10.79)..controls(39.99,8.91)and(39.37,7.75)..(38.98,7.17)..controls(38.59,6.6)and(38.43,6.62)..(38.82,5.97)..controls(39.21,5.33)and(40.15,4.02)..(43.29,3.62)..controls(46.44,3.23)and(51.79,3.75)..(55.85,4)..controls(59.91,4.26)and(62.68,4.24)..(64.26,4.57)..controls(65.84,4.89)and(66.23,5.56)..(66.31,8.17)..controls(66.39,10.77)and(66.16,15.33)..(66.29,19.62)..controls(66.41,23.92)and(66.89,27.96)..(67.24,30.39)..controls(67.58,32.82)and(67.8,33.64)..(66.35,34.45)..controls(64.9,35.26)and(61.78,36.05)..(60.15,36)..controls(58.52,35.96)and(58.38,35.07)..(58.2,34.43)..controls(58.02,33.8)and(57.8,33.42)..(57.05,30.7)--cycle;
\path[fill=pwPencilFill] (28.35,21.26)..controls(31.27,22.81)and(32.74,25)..(33.29,27.24)..controls(33.85,29.49)and(33.5,31.77)..(33.39,33.12)..controls(33.28,34.46)and(33.41,34.86)..(34.96,35.21)..controls(36.51,35.55)and(39.46,35.85)..(41.13,35.63)..controls(42.79,35.41)and(43.16,34.69)..(43.45,32.05)..controls(43.73,29.42)and(43.92,24.87)..(39.44,22.21)..controls(34.95,19.55)and(25.79,18.77)..(21.22,18.37)..controls(16.64,17.97)and(16.66,17.95)..(18.86,18.38)..controls(21.05,18.82)and(25.43,19.72)..(28.35,21.26)--cycle;
\path[fill=pwSeq] (46.07,38.96)..controls(47.78,39.27)and(50.45,39.34)..(52.15,39.04)..controls(53.85,38.73)and(54.57,38.03)..(54.52,36.52)..controls(54.47,35.01)and(53.65,32.69)..(51.5,31.63)..controls(49.34,30.57)and(45.85,30.76)..(44.19,31.96)..controls(42.54,33.16)and(42.72,35.36)..(43.18,36.73)..controls(43.64,38.1)and(44.37,38.65)..(46.07,38.96)--cycle;
\path[fill=pwDoor] (80.82,27.14)..controls(79.31,24.3)and(79.37,24.24)..(80.08,23.11)..controls(80.8,21.99)and(82.16,19.8)..(83.12,18.79)..controls(84.08,17.79)and(84.63,17.97)..(87.62,18.99)..controls(90.61,20.02)and(96.03,21.89)..(96.58,25.73)..controls(97.14,29.58)and(92.82,35.4)..(89.12,35.5)..controls(85.41,35.6)and(82.33,29.98)..(80.82,27.14)--cycle;
\path[fill=pwSeq] (73.38,33.54)..controls(74.99,33.13)and(77.55,31.77)..(78.03,29.84)..controls(78.5,27.91)and(76.89,25.42)..(74.94,24.8)..controls(72.99,24.17)and(70.71,25.4)..(69.91,27.05)..controls(69.1,28.7)and(69.78,30.77)..(70.44,32.08)..controls(71.11,33.39)and(71.76,33.95)..(73.38,33.54)--cycle;
\path[fill=pwSeq] (28.01,34.75)..controls(29.68,35.02)and(30.27,34.09)..(31.02,32.66)..controls(31.77,31.23)and(32.68,29.3)..(32.01,27.71)..controls(31.34,26.13)and(29.1,24.89)..(26.97,25.59)..controls(24.84,26.28)and(22.82,28.91)..(23.19,30.96)..controls(23.57,33)and(26.33,34.48)..(28.01,34.75)--cycle;
\draw[ipeheavier] (16.58,18.52)..controls(28.66,42.24)and(76.66,38.24)..(84.66,18.24);
\path[fill=pwCrossFill] (39.06,8.63)..controls(39.48,10.18)and(40.3,13.35)..(41.68,16.53)..controls(43.07,19.7)and(45.02,22.89)..(47.74,25.85)..controls(50.45,28.82)and(53.93,31.56)..(55.69,32.97)..controls(57.46,34.38)and(57.52,34.46)..(57.6,34.52)..controls(57.68,34.57)and(57.78,34.59)..(56.98,32.52)..controls(56.19,30.45)and(54.5,26.28)..(52.76,23.55)..controls(51.02,20.81)and(49.23,19.51)..(46.86,17.03)..controls(44.49,14.54)and(41.54,10.88)..(40.08,9.01)..controls(38.62,7.15)and(38.64,7.07)..(39.06,8.63)--cycle;
\path[fill=pwLock] (57.81,34.42)..controls(53.28,40.59)and(54.63,43)..(56.32,43.89)..controls(58.01,44.78)and(60.04,44.15)..(60.52,42.76)..controls(61,41.37)and(59.92,39.22)..(58.07,34.82);
\path[fill=pwSeq] (27.03,14.91)..controls(28.79,14.19)and(29.49,13.73)..(31.2,12.88)..controls(32.92,12.03)and(35.65,10.79)..(37.12,9.04)..controls(38.58,7.29)and(38.77,5.03)..(35.15,4.97)..controls(31.54,4.91)and(24.1,7.05)..(20.89,9.52)..controls(17.67,11.99)and(18.66,14.81)..(20.56,15.72)..controls(22.46,16.62)and(25.27,15.63)..(27.03,14.91)--cycle;
\path[fill=pwSeq] (74.07,13.44)..controls(76.34,14.45)and(79.02,15.85)..(81.13,15.47)..controls(83.24,15.09)and(84.77,12.93)..(83.53,10.65)..controls(82.29,8.37)and(78.27,5.96)..(75.24,6.03)..controls(72.2,6.1)and(70.16,8.65)..(70.06,10.23)..controls(69.96,11.81)and(71.8,12.43)..(74.07,13.44)--cycle;
\draw[ipeheavier] (16.66,18.24)..controls(20.66,2.24)and(80.66,2.24)..(84.66,18.24);
\node[pwpole] at (16.88,18.41) {};
\node[pwpole] at (84.53,18.60) {};
\node[ipel] at (4.58,10.52) {$p_{1}$};
\pwdisks{1.8}{66/7.36}
\node[ipel] at (17.03,2.88) {${\sf S}_1$};
\node[ipel] at (78.64,3.61) {${\sf S}$};
\pwdisks{1.8}{38.65/6.86}
\node[ipel] at (87.41,12.61) {$p_{2}$};
\node[ipel] at (73.87,33.61) {${\sf S}$};
\pwdisks{1.8}{22.31/25.83}
\node[ipel] at (21,35.27) {${\sf S}$};
\pwdisks{1.8}{42.61/34.42,57.47/34.26,34.26/32.34}
\node[ipel] at (35.57,24.06) {${\sf P}$};
\node[ipel] at (34.57,12.36) {${\sf L}$};
\node[ipel] at (56.2,11.33) {${\sf F}$};
\pwdisks{1.8}{67.14/32.3}
\node[ipel] at (84.76,22.73) {${\sf D}^*$};
\pwdisks{1.8}{80.14/25.11}
\node[ipel] at (43.06,41.98) {${\sf S}_1$};
\node[ipel] at (61.49,38.77) {${\sf H}$};
\node[ipel] at (8.03,26.46) {${\sf D}$};}
\pwdeffig{IB22biix}{%
\useasboundingbox (0,0) rectangle (196.84,52.4);
\path[fill=pwDoorTrivial] (173.62,39.05)..controls(170.68,36.78)and(172.61,35.66)..(173.27,33.31)..controls(173.93,30.96)and(173.32,27.39)..(174.83,24.99)..controls(176.33,22.59)and(179.96,21.36)..(181.75,20.73)..controls(183.54,20.1)and(183.5,20.08)..(184.74,20.4)..controls(185.98,20.73)and(188.51,21.39)..(189.97,26.08)..controls(191.43,30.77)and(191.81,39.49)..(188.1,42.13)..controls(184.38,44.77)and(176.56,41.33)..(173.62,39.05)--cycle;
\path[fill=pwDoorTrivial] (73.67,37.58)..controls(71.1,36.37)and(73.03,35.25)..(73.69,32.9)..controls(74.35,30.56)and(73.74,26.99)..(75.25,24.58)..controls(76.76,22.18)and(80.39,20.95)..(82.18,20.32)..controls(83.97,19.69)and(83.92,19.67)..(85.16,20)..controls(86.4,20.32)and(88.93,20.98)..(90.02,24.61)..controls(91.11,28.24)and(90.75,34.82)..(87.04,37.46)..controls(83.32,40.1)and(76.25,38.8)..(73.67,37.58)--cycle;
\path[fill=pwPencilFill] (125.72,23.69)..controls(128.63,25.06)and(131.07,26.28)..(132.12,28.22)..controls(133.17,30.16)and(132.84,32.81)..(132.75,34.33)..controls(132.65,35.85)and(132.79,36.25)..(136.79,36.95)..controls(140.79,37.65)and(148.65,38.65)..(152.64,38.23)..controls(156.64,37.81)and(156.76,35.97)..(155.24,34.72)..controls(153.73,33.47)and(150.56,32.82)..(147.19,30.92)..controls(143.83,29.02)and(140.26,25.88)..(135.02,23.75)..controls(129.79,21.62)and(122.89,20.5)..(119.45,19.93)..controls(116.01,19.36)and(116.03,19.34)..(117.73,20.08)..controls(119.43,20.82)and(122.81,22.33)..(125.72,23.69)--cycle;
\path[fill=pwPencilFill] (25.49,23.78)..controls(28.4,25.15)and(30.83,26.37)..(31.89,28.31)..controls(32.94,30.25)and(32.61,32.9)..(32.51,34.42)..controls(32.41,35.95)and(32.55,36.34)..(36.55,37.04)..controls(40.55,37.74)and(48.41,38.74)..(52.41,38.32)..controls(56.4,37.9)and(56.53,36.06)..(55.01,34.81)..controls(53.49,33.57)and(50.32,32.91)..(46.96,31.01)..controls(43.59,29.11)and(40.02,25.97)..(34.79,23.84)..controls(29.55,21.72)and(22.66,20.59)..(19.22,20.02)..controls(15.78,19.45)and(15.8,19.43)..(17.5,20.17)..controls(19.2,20.91)and(22.58,22.42)..(25.49,23.78)--cycle;
\draw[ipeheavier] (174.34,30.31)--(185.79,29.83)--(183.48,20.59);
\path[fill=pwDoor] (7.04,35.78)..controls(4.79,32.87)and(4.64,28.32)..(6.57,25.38)..controls(8.49,22.44)and(12.49,21.11)..(14.49,20.44)..controls(16.49,19.78)and(16.49,19.78)..(17.55,20.15)..controls(18.61,20.52)and(20.72,21.27)..(20.97,24.84)..controls(21.23,28.41)and(19.63,34.82)..(16.64,37.38)..controls(13.66,39.95)and(9.3,38.69)..(7.04,35.78)--cycle;
\path[fill=pwZone] (56,32.06)..controls(55.25,29.34)and(53.98,24.27)..(51.15,20.45)..controls(48.32,16.62)and(43.93,14.03)..(41.43,12.15)..controls(38.94,10.27)and(38.32,9.11)..(37.93,8.53)..controls(37.54,7.96)and(37.38,7.97)..(37.77,7.33)..controls(38.15,6.69)and(39.1,5.38)..(42.24,4.98)..controls(45.39,4.59)and(50.74,5.11)..(54.8,5.36)..controls(58.86,5.62)and(61.63,5.6)..(63.21,5.93)..controls(64.79,6.25)and(65.18,6.92)..(65.26,9.53)..controls(65.34,12.13)and(65.11,16.68)..(66.73,20.31)..controls(68.36,23.93)and(71.83,26.62)..(73.89,29.42)..controls(75.96,32.21)and(76.61,35.12)..(73.66,36.6)..controls(70.71,38.08)and(64.16,38.14)..(60.81,37.73)..controls(57.47,37.31)and(57.33,36.42)..(57.15,35.79)..controls(56.97,35.16)and(56.75,34.78)..(56,32.06)--cycle;
\path[fill=pwSeq] (26.95,36.11)..controls(28.63,36.38)and(29.22,35.45)..(29.97,34.02)..controls(30.72,32.59)and(31.62,30.66)..(30.96,29.07)..controls(30.29,27.49)and(28.05,26.25)..(25.92,26.95)..controls(23.79,27.64)and(21.77,30.27)..(22.14,32.31)..controls(22.51,34.36)and(25.28,35.84)..(26.95,36.11)--cycle;
\draw[ipeheavier] (15.53,19.88)..controls(27.61,43.6)and(75.61,39.6)..(83.61,19.6);
\path[fill=pwCrossFill] (38.01,9.98)..controls(38.43,11.53)and(39.25,14.71)..(40.63,17.89)..controls(42.02,21.06)and(43.97,24.25)..(46.68,27.21)..controls(49.4,30.18)and(52.87,32.92)..(54.64,34.33)..controls(56.41,35.74)and(56.47,35.82)..(56.55,35.88)..controls(56.63,35.93)and(56.73,35.95)..(55.93,33.88)..controls(55.13,31.81)and(53.44,27.64)..(51.7,24.91)..controls(49.96,22.17)and(48.17,20.87)..(45.81,18.39)..controls(43.44,15.9)and(40.49,12.24)..(39.03,10.37)..controls(37.57,8.51)and(37.59,8.43)..(38.01,9.98)--cycle;
\path[fill=pwLock] (56.76,35.78)..controls(52.22,41.95)and(53.58,44.36)..(55.27,45.25)..controls(56.96,46.14)and(58.99,45.51)..(59.47,44.12)..controls(59.95,42.73)and(58.87,40.58)..(57.02,36.18);
\path[fill=pwSeq] (25.98,16.27)..controls(27.73,15.55)and(28.43,15.09)..(30.15,14.24)..controls(31.87,13.39)and(34.6,12.15)..(36.06,10.4)..controls(37.53,8.65)and(37.72,6.39)..(34.1,6.33)..controls(30.48,6.27)and(23.05,8.41)..(19.83,10.88)..controls(16.61,13.35)and(17.61,16.16)..(19.51,17.07)..controls(21.41,17.98)and(24.22,16.99)..(25.98,16.27)--cycle;
\path[fill=pwSeq] (73.02,14.8)..controls(75.28,15.81)and(77.97,17.21)..(80.08,16.83)..controls(82.19,16.45)and(83.72,14.29)..(82.48,12.01)..controls(81.24,9.73)and(77.22,7.32)..(74.18,7.39)..controls(71.15,7.46)and(69.1,10.01)..(69,11.59)..controls(68.9,13.17)and(70.75,13.79)..(73.02,14.8)--cycle;
\draw[ipeheavier] (15.61,19.6)..controls(19.61,3.6)and(79.61,3.6)..(83.61,19.6);
\node[pwpole] at (15.83,19.77) {};
\node[pwpole] at (83.48,19.96) {};
\node[ipel] at (3.53,11.88) {$p_{1}$};
\pwdisks{1.8}{64.95/8.72}
\node[ipel] at (15.98,4.24) {${\sf S}_1$};
\node[ipel] at (77.59,4.97) {${\sf S}$};
\pwdisks{1.8}{37.6/8.22}
\node[ipel] at (86.35,13.97) {$p_{2}$};
\pwdisks{1.8}{21.26/27.19}
\node[ipel] at (19.95,36.63) {${\sf S}$};
\pwdisks{1.8}{56.42/35.61,33.21/33.7}
\node[ipel] at (34.52,25.41) {${\sf P}$};
\node[ipel] at (33.52,13.72) {${\sf L}$};
\node[ipel] at (55.14,12.68) {${\sf F}$};
\pwdisks{1.8}{74.04/30.23}
\node[ipel] at (61.58,38.85) {${\sf H}$};
\draw[ipeheavier] (74.95,29.97)--(82.98,21.56);
\path[fill=pwDoor] (107.71,35.81)..controls(105.46,32.9)and(104.98,28.34)..(106.73,25.39)..controls(108.49,22.44)and(112.49,21.11)..(114.49,20.44)..controls(116.49,19.78)and(116.49,19.78)..(117.55,20.15)..controls(118.61,20.52)and(120.72,21.27)..(120.97,24.84)..controls(121.23,28.41)and(119.63,34.82)..(116.81,37.39)..controls(114,39.97)and(109.97,38.71)..(107.71,35.81)--cycle;
\path[fill=pwZone] (156,32.06)..controls(155.25,29.34)and(153.98,24.27)..(151.15,20.45)..controls(148.32,16.62)and(143.93,14.03)..(141.43,12.15)..controls(138.94,10.27)and(138.32,9.11)..(137.93,8.53)..controls(137.54,7.96)and(137.38,7.97)..(137.77,7.33)..controls(138.15,6.69)and(139.1,5.38)..(142.24,4.98)..controls(145.39,4.59)and(150.74,5.11)..(154.8,5.36)..controls(158.86,5.62)and(161.63,5.6)..(163.21,5.93)..controls(164.79,6.25)and(165.18,6.92)..(165.26,9.53)..controls(165.34,12.13)and(165.11,16.68)..(166.73,20.31)..controls(168.36,23.93)and(171.83,26.62)..(173.57,28.55)..controls(175.31,30.48)and(175.32,31.65)..(175.35,33.07)..controls(175.38,34.5)and(175.44,36.18)..(172.48,37.08)..controls(169.53,37.98)and(163.57,38.09)..(160.52,37.7)..controls(157.47,37.31)and(157.33,36.42)..(157.15,35.79)..controls(156.97,35.16)and(156.75,34.78)..(156,32.06)--cycle;
\path[fill=pwSeq] (126.95,36.11)..controls(128.63,36.38)and(129.22,35.45)..(129.97,34.02)..controls(130.72,32.59)and(131.62,30.66)..(130.96,29.07)..controls(130.29,27.49)and(128.05,26.25)..(125.92,26.95)..controls(123.79,27.64)and(121.77,30.27)..(122.14,32.31)..controls(122.51,34.36)and(125.28,35.84)..(126.95,36.11)--cycle;
\draw[ipeheavier] (115.53,19.88)..controls(127.77,37.56)and(147.34,40.9)..(174.25,29.89);
\path[fill=pwCrossFill] (138.01,9.98)..controls(138.43,11.53)and(139.25,14.71)..(140.63,17.89)..controls(142.02,21.06)and(143.97,24.25)..(146.68,27.21)..controls(149.4,30.18)and(152.87,32.92)..(154.64,34.33)..controls(156.41,35.74)and(156.47,35.82)..(156.55,35.88)..controls(156.63,35.93)and(156.73,35.95)..(155.93,33.88)..controls(155.13,31.81)and(153.44,27.64)..(151.7,24.91)..controls(149.96,22.17)and(148.17,20.87)..(145.81,18.39)..controls(143.44,15.9)and(140.49,12.24)..(139.03,10.37)..controls(137.57,8.51)and(137.59,8.43)..(138.01,9.98)--cycle;
\path[fill=pwLock] (156.76,35.78)..controls(152.22,41.95)and(153.58,44.36)..(155.27,45.25)..controls(156.96,46.14)and(158.99,45.51)..(159.47,44.12)..controls(159.94,42.73)and(158.87,40.58)..(157.02,36.18);
\path[fill=pwSeq] (125.98,16.27)..controls(127.73,15.55)and(128.43,15.09)..(130.15,14.24)..controls(131.87,13.39)and(134.6,12.15)..(136.06,10.4)..controls(137.53,8.65)and(137.72,6.39)..(134.1,6.33)..controls(130.48,6.27)and(123.05,8.41)..(119.83,10.88)..controls(116.61,13.35)and(117.61,16.16)..(119.51,17.07)..controls(121.41,17.98)and(124.22,16.99)..(125.98,16.27)--cycle;
\path[fill=pwSeq] (173.02,14.8)..controls(175.28,15.81)and(177.97,17.21)..(180.08,16.83)..controls(182.19,16.45)and(183.72,14.29)..(182.48,12.01)..controls(181.24,9.73)and(177.22,7.32)..(174.18,7.39)..controls(171.15,7.46)and(169.1,10.01)..(169,11.59)..controls(168.9,13.17)and(170.75,13.79)..(173.02,14.8)--cycle;
\draw[ipeheavier] (115.61,19.6)..controls(119.61,3.6)and(179.61,3.6)..(183.61,19.6);
\node[pwpole] at (115.83,19.77) {};
\node[pwpole] at (183.48,19.96) {};
\node[ipel] at (103.53,11.88) {$p_{1}$};
\pwdisks{1.8}{164.95/8.72}
\node[ipel] at (115.98,4.24) {${\sf S}_1$};
\node[ipel] at (177.59,4.97) {${\sf S}$};
\pwdisks{1.8}{137.6/8.22}
\node[ipel] at (186.35,13.97) {$p_{2}$};
\pwdisks{1.8}{121.26/27.19}
\node[ipel] at (119.95,36.63) {${\sf S}$};
\pwdisks{1.8}{156.42/35.61,133.21/33.7}
\node[ipel] at (134.52,25.41) {${\sf P}$};
\node[ipel] at (133.52,13.72) {${\sf L}$};
\node[ipel] at (155.14,12.68) {${\sf F}$};
\pwdisks{1.8}{174.04/30.23}
\node[ipel] at (161.58,38.85) {${\sf H}$};
\pwdisks{1.8}{185.71/30.07}
\node[ipel] at (180.98,32.94) {$x$};
\node[ipel] at (7.29,27.34) {${\sf D}^*$};
\node[ipel] at (107.79,27.19) {${\sf D}^*$};}
\pwdeffig{IB22biixx}{%
\useasboundingbox (0,0) rectangle (220.4,108.61);
\path[fill=pwDoor] (83.85,96.87)..controls(79.37,94.71)and(78.96,91.24)..(79.14,87.71)..controls(79.32,84.19)and(80.08,80.61)..(81.8,78.3)..controls(83.52,75.99)and(86.19,74.94)..(88.68,74.7)..controls(91.16,74.46)and(93.46,75.01)..(95.46,75.68)..controls(97.46,76.35)and(99.18,77.14)..(100.79,81.33)..controls(102.4,85.52)and(103.91,93.13)..(100.39,96.5)..controls(96.87,99.88)and(88.33,99.02)..(83.85,96.87)--cycle;
\path[fill=pwDoor] (195.85,96.87)..controls(191.37,94.71)and(190.96,91.24)..(191.14,87.71)..controls(191.32,84.19)and(192.08,80.61)..(193.8,78.3)..controls(195.52,75.99)and(198.19,74.94)..(200.68,74.7)..controls(203.16,74.46)and(205.46,75.01)..(207.46,75.68)..controls(209.46,76.35)and(211.18,77.14)..(212.79,81.33)..controls(214.4,85.52)and(215.91,93.13)..(212.39,96.5)..controls(208.87,99.88)and(200.33,99.02)..(195.85,96.87)--cycle;
\path[fill=pwDoor] (85.23,41.43)..controls(80.42,39.67)and(78.49,36.92)..(77.86,35.14)..controls(77.22,33.36)and(77.89,32.57)..(78.6,30.38)..controls(79.32,28.19)and(80.08,24.61)..(81.8,22.3)..controls(83.52,19.99)and(86.19,18.94)..(88.68,18.7)..controls(91.16,18.46)and(93.45,19.01)..(95.46,19.68)..controls(97.46,20.35)and(99.18,21.14)..(100.79,25.33)..controls(102.4,29.52)and(103.9,37.13)..(100.81,40.54)..controls(97.72,43.96)and(90.03,43.2)..(85.23,41.43)--cycle;
\path[fill=pwDoor] (197.15,40.73)..controls(192.28,38.98)and(190.21,36.24)..(189.58,34.47)..controls(188.95,32.69)and(189.75,31.87)..(190.53,29.68)..controls(191.31,27.48)and(192.08,23.9)..(193.8,21.59)..controls(195.52,19.28)and(198.19,18.24)..(200.67,17.99)..controls(203.16,17.75)and(205.45,18.3)..(207.46,18.97)..controls(209.46,19.64)and(211.18,20.43)..(212.79,24.62)..controls(214.4,28.81)and(215.9,36.42)..(212.81,39.83)..controls(209.72,43.25)and(202.03,42.49)..(197.15,40.73)--cycle;
\path[fill=pwPencilFill] (31.27,78.77)..controls(34.18,80.13)and(36.62,81.36)..(37.67,83.29)..controls(38.73,85.23)and(38.39,87.88)..(38.3,89.4)..controls(38.2,90.93)and(38.34,91.33)..(42.34,92.02)..controls(46.34,92.72)and(54.2,93.72)..(58.2,93.3)..controls(62.19,92.88)and(62.32,91.04)..(60.8,89.8)..controls(59.28,88.55)and(56.11,87.89)..(52.74,85.99)..controls(49.38,84.09)and(45.81,80.96)..(40.57,78.83)..controls(35.34,76.7)and(28.44,75.58)..(25.01,75.0)..controls(21.57,74.43)and(21.58,74.41)..(23.28,75.15)..controls(24.98,75.9)and(28.36,77.4)..(31.27,78.77)--cycle;
\path[fill=pwDoorAny] (14.98,90.46)..controls(12.72,87.55)and(11.55,83.14)..(12.97,80.28)..controls(14.38,77.41)and(18.38,76.07)..(20.38,75.41)..controls(22.38,74.74)and(22.38,74.74)..(23.44,75.11)..controls(24.49,75.48)and(26.61,76.23)..(26.86,79.8)..controls(27.12,83.38)and(25.52,89.78)..(23.04,92.28)..controls(20.57,94.77)and(17.23,93.36)..(14.98,90.46)--cycle;
\path[fill=pwZone] (61.89,87.02)..controls(61.14,84.3)and(59.87,79.24)..(57.04,75.41)..controls(54.21,71.58)and(49.82,68.99)..(47.32,67.12)..controls(44.82,65.24)and(44.21,64.07)..(43.82,63.49)..controls(43.43,62.92)and(43.26,62.94)..(43.65,62.29)..controls(44.04,61.65)and(44.98,60.34)..(48.13,59.95)..controls(51.27,59.55)and(56.62,60.07)..(60.68,60.33)..controls(64.74,60.58)and(67.52,60.56)..(69.1,60.89)..controls(70.68,61.21)and(71.06,61.88)..(71.14,64.49)..controls(71.22,67.1)and(71.0,71.65)..(72.62,75.27)..controls(74.24,78.89)and(77.72,81.58)..(79.74,83.92)..controls(81.77,86.25)and(82.35,88.22)..(81.57,89.32)..controls(80.8,90.41)and(78.67,90.62)..(75.43,91.11)..controls(72.19,91.61)and(67.84,92.39)..(65.6,92.33)..controls(63.36,92.28)and(63.22,91.39)..(63.04,90.75)..controls(62.86,90.12)and(62.64,89.75)..(61.89,87.02)--cycle;
\path[fill=pwSeq] (32.84,91.07)..controls(34.52,91.34)and(35.11,90.42)..(35.86,88.99)..controls(36.61,87.56)and(37.51,85.62)..(36.84,84.04)..controls(36.18,82.45)and(33.94,81.21)..(31.81,81.91)..controls(29.68,82.6)and(27.66,85.23)..(28.03,87.28)..controls(28.4,89.33)and(31.16,90.8)..(32.84,91.07)--cycle;
\draw[ipeheavier] (21.41,74.84)..controls(33.49,98.56)and(81.49,94.56)..(89.49,74.56);
\path[fill=pwCrossFill] (43.9,64.95)..controls(44.32,66.5)and(45.14,69.67)..(46.52,72.85)..controls(47.9,76.03)and(49.86,79.21)..(52.57,82.18)..controls(55.29,85.14)and(58.76,87.88)..(60.53,89.29)..controls(62.3,90.71)and(62.36,90.79)..(62.44,90.84)..controls(62.52,90.89)and(62.61,90.92)..(61.82,88.84)..controls(61.02,86.77)and(59.33,82.6)..(57.59,79.87)..controls(55.85,77.13)and(54.06,75.83)..(51.69,73.35)..controls(49.33,70.87)and(46.38,67.2)..(44.92,65.34)..controls(43.46,63.47)and(43.48,63.4)..(43.9,64.95)--cycle;
\path[fill=pwLock] (62.65,90.75)..controls(58.11,96.91)and(59.46,99.32)..(61.15,100.21)..controls(62.85,101.1)and(64.88,100.47)..(65.35,99.08)..controls(65.83,97.7)and(64.76,95.55)..(62.91,91.14);
\path[fill=pwSeq] (31.86,71.23)..controls(33.62,70.51)and(34.32,70.06)..(36.04,69.21)..controls(37.75,68.36)and(40.49,67.11)..(41.95,65.36)..controls(43.41,63.61)and(43.61,61.35)..(39.99,61.29)..controls(36.37,61.23)and(28.94,63.37)..(25.72,65.84)..controls(22.5,68.32)and(23.49,71.13)..(25.4,72.04)..controls(27.3,72.95)and(30.11,71.95)..(31.86,71.23)--cycle;
\path[fill=pwSeq] (78.91,69.76)..controls(81.17,70.77)and(83.86,72.17)..(85.96,71.8)..controls(88.07,71.42)and(89.61,69.26)..(88.37,66.97)..controls(87.12,64.69)and(83.1,62.29)..(80.07,62.36)..controls(77.04,62.43)and(74.99,64.97)..(74.89,66.55)..controls(74.79,68.14)and(76.64,68.75)..(78.91,69.76)--cycle;
\draw[ipeheavier] (21.49,74.56)..controls(25.49,58.56)and(85.49,58.56)..(89.49,74.56);
\node[pwpole] at (21.72,74.74) {};
\node[ipel] at (9.41,66.84) {$p_{1}$};
\pwdisks{1.8}{70.83/63.69}
\node[ipel] at (21.87,59.2) {${\sf S}_1$};
\node[ipel] at (83.47,59.93) {${\sf S}$};
\pwdisks{1.8}{43.49/63.19}
\node[ipel] at (15.61,81.79) {${\sf D}$};
\node[ipel] at (92.24,68.93) {$p_{2}$};
\pwdisks{1.8}{27.15/82.15}
\node[ipel] at (25.83,91.59) {${\sf S}$};
\pwdisks{1.8}{62.31/90.58,39.1/88.66}
\node[ipel] at (40.41,80.38) {${\sf P}$};
\node[ipel] at (39.4,68.68) {${\sf L}$};
\node[ipel] at (61.03,67.65) {${\sf F}$};
\node[ipel] at (67.47,93.81) {${\sf H}$};
\path[fill=pwLateral] (88.35,75.4)..controls(87.38,75.8)and(85.56,76.61)..(84.2,77.73)..controls(82.83,78.85)and(81.92,80.27)..(81.39,81.53)..controls(80.86,82.78)and(80.71,83.86)..(80.59,84.4)..controls(80.47,84.95)and(80.39,84.95)..(81.26,84.72)..controls(82.14,84.49)and(83.98,84.03)..(85.36,83.17)..controls(86.75,82.31)and(87.69,81.04)..(88.25,79.52)..controls(88.8,77.99)and(88.97,76.21)..(89.13,75.4)..controls(89.29,74.6)and(89.44,74.79)..(89.44,74.89)..controls(89.45,74.98)and(89.32,74.99)..(88.35,75.4)--cycle;
\pwdisks{1.8}{79.93/85.2}
\node[pwpole] at (89.37,74.92) {};
\node[ipel] at (90.13,79.36) {${\sf L}^*$};
\draw[ipeheavier] (80.22,85.35)..controls(83.07,82.65)and(85.69,79.72)..(88.08,76.56);
\path[fill=pwPencilFill] (143.27,78.77)..controls(146.18,80.13)and(148.62,81.36)..(149.67,83.29)..controls(150.73,85.23)and(150.39,87.88)..(150.3,89.4)..controls(150.2,90.93)and(150.34,91.33)..(154.34,92.02)..controls(158.34,92.72)and(166.2,93.72)..(170.2,93.3)..controls(174.19,92.88)and(174.32,91.04)..(172.8,89.8)..controls(171.28,88.55)and(168.11,87.89)..(164.74,85.99)..controls(161.38,84.09)and(157.81,80.96)..(152.57,78.83)..controls(147.34,76.7)and(140.44,75.58)..(137.01,75.0)..controls(133.57,74.43)and(133.58,74.41)..(135.28,75.15)..controls(136.98,75.9)and(140.36,77.4)..(143.27,78.77)--cycle;
\path[fill=pwDoorAny] (126.98,90.46)..controls(124.72,87.55)and(123.55,83.14)..(124.97,80.28)..controls(126.38,77.41)and(130.38,76.07)..(132.38,75.41)..controls(134.38,74.74)and(134.38,74.74)..(135.44,75.11)..controls(136.49,75.48)and(138.61,76.23)..(138.86,79.8)..controls(139.12,83.38)and(137.52,89.78)..(135.04,92.28)..controls(132.57,94.77)and(129.23,93.36)..(126.98,90.46)--cycle;
\path[fill=pwZone] (173.89,87.02)..controls(173.14,84.3)and(171.87,79.24)..(169.04,75.41)..controls(166.21,71.58)and(161.82,68.99)..(159.32,67.12)..controls(156.82,65.24)and(156.21,64.07)..(155.82,63.49)..controls(155.43,62.92)and(155.26,62.94)..(155.65,62.29)..controls(156.04,61.65)and(156.98,60.34)..(160.13,59.95)..controls(163.27,59.55)and(168.62,60.07)..(172.68,60.33)..controls(176.74,60.58)and(179.52,60.56)..(181.1,60.89)..controls(182.68,61.21)and(183.06,61.88)..(183.14,64.49)..controls(183.22,67.1)and(183.0,71.65)..(184.62,75.27)..controls(186.24,78.89)and(189.72,81.58)..(191.74,83.92)..controls(193.77,86.25)and(194.35,88.22)..(193.57,89.32)..controls(192.8,90.41)and(190.67,90.62)..(187.43,91.11)..controls(184.19,91.61)and(179.84,92.39)..(177.6,92.33)..controls(175.36,92.28)and(175.22,91.39)..(175.04,90.75)..controls(174.86,90.12)and(174.64,89.75)..(173.89,87.02)--cycle;
\path[fill=pwSeq] (144.84,91.07)..controls(146.52,91.34)and(147.11,90.42)..(147.86,88.99)..controls(148.61,87.56)and(149.51,85.62)..(148.84,84.04)..controls(148.18,82.45)and(145.94,81.21)..(143.81,81.91)..controls(141.68,82.6)and(139.66,85.23)..(140.03,87.28)..controls(140.4,89.33)and(143.16,90.8)..(144.84,91.07)--cycle;
\draw[ipeheavier] (133.41,74.84)..controls(145.49,98.56)and(193.49,94.56)..(201.49,74.56);
\path[fill=pwCrossFill] (155.9,64.95)..controls(156.32,66.5)and(157.14,69.67)..(158.52,72.85)..controls(159.9,76.03)and(161.86,79.21)..(164.57,82.18)..controls(167.29,85.14)and(170.76,87.88)..(172.53,89.29)..controls(174.3,90.71)and(174.36,90.79)..(174.44,90.84)..controls(174.52,90.89)and(174.61,90.92)..(173.82,88.84)..controls(173.02,86.77)and(171.33,82.6)..(169.59,79.87)..controls(167.85,77.13)and(166.06,75.83)..(163.69,73.35)..controls(161.33,70.87)and(158.38,67.2)..(156.92,65.34)..controls(155.46,63.47)and(155.48,63.4)..(155.9,64.95)--cycle;
\path[fill=pwLock] (174.65,90.75)..controls(170.11,96.91)and(171.46,99.32)..(173.15,100.21)..controls(174.85,101.1)and(176.88,100.47)..(177.35,99.08)..controls(177.83,97.7)and(176.76,95.55)..(174.91,91.14);
\path[fill=pwSeq] (143.86,71.23)..controls(145.62,70.51)and(146.32,70.06)..(148.04,69.21)..controls(149.75,68.36)and(152.49,67.11)..(153.95,65.36)..controls(155.41,63.61)and(155.61,61.35)..(151.99,61.29)..controls(148.37,61.23)and(140.94,63.37)..(137.72,65.84)..controls(134.5,68.32)and(135.49,71.13)..(137.4,72.04)..controls(139.3,72.95)and(142.11,71.95)..(143.86,71.23)--cycle;
\path[fill=pwSeq] (190.91,69.76)..controls(193.17,70.77)and(195.86,72.17)..(197.96,71.8)..controls(200.07,71.42)and(201.61,69.26)..(200.37,66.97)..controls(199.12,64.69)and(195.1,62.29)..(192.07,62.36)..controls(189.04,62.43)and(186.99,64.97)..(186.89,66.55)..controls(186.79,68.14)and(188.64,68.75)..(190.91,69.76)--cycle;
\draw[ipeheavier] (133.49,74.56)..controls(137.49,58.56)and(197.49,58.56)..(201.49,74.56);
\node[pwpole] at (133.72,74.74) {};
\node[ipel] at (121.41,66.84) {$p_{1}$};
\pwdisks{1.8}{182.83/63.69}
\node[ipel] at (133.87,59.2) {${\sf S}_1$};
\node[ipel] at (195.47,59.93) {${\sf S}$};
\pwdisks{1.8}{155.49/63.19}
\node[ipel] at (127.61,81.79) {${\sf D}$};
\node[ipel] at (204.24,68.93) {$p_{2}$};
\pwdisks{1.8}{139.15/82.15}
\node[ipel] at (137.83,91.59) {${\sf S}$};
\pwdisks{1.8}{174.31/90.58,151.1/88.66}
\node[ipel] at (152.41,80.38) {${\sf P}$};
\node[ipel] at (151.4,68.68) {${\sf L}$};
\node[ipel] at (173.03,67.65) {${\sf F}$};
\node[ipel] at (179.47,93.81) {${\sf H}$};
\path[fill=pwLateral] (200.35,75.4)..controls(199.38,75.8)and(197.56,76.61)..(196.2,77.73)..controls(194.83,78.85)and(193.92,80.27)..(193.39,81.53)..controls(192.86,82.78)and(192.71,83.86)..(192.59,84.4)..controls(192.47,84.95)and(192.39,84.95)..(193.26,84.72)..controls(194.14,84.49)and(195.98,84.03)..(197.36,83.17)..controls(198.75,82.31)and(199.69,81.04)..(200.25,79.52)..controls(200.8,77.99)and(200.97,76.21)..(201.13,75.4)..controls(201.29,74.6)and(201.44,74.79)..(201.44,74.89)..controls(201.45,74.98)and(201.32,74.99)..(200.35,75.4)--cycle;
\pwdisks{1.8}{191.93/85.2}
\node[pwpole] at (201.37,74.92) {};
\node[ipel] at (202.13,79.36) {${\sf L}^*$};
\draw[ipeheavier] (192.22,85.35)..controls(195.07,82.65)and(197.69,79.72)..(200.08,76.56);
\draw[ipeheavier] (195.01,89.02)--(192.03,85.23);
\path[fill=pwCat] (195.04,88.78)--(196.11,95.99)--(202.25,97.34)--(202.27,91.75)--cycle;
\pwdisks{1.8}{195.14/89.0}
\node[ipel] at (203.52,89.94) {${\sf R}_{1}$};
\path[fill=pwPencilFill] (31.05,22.68)..controls(33.96,24.04)and(36.4,25.27)..(37.45,27.2)..controls(38.5,29.14)and(38.17,31.79)..(38.08,33.32)..controls(37.98,34.84)and(38.12,35.24)..(42.12,35.94)..controls(46.12,36.63)and(53.98,37.63)..(57.97,37.21)..controls(61.97,36.79)and(62.09,34.96)..(60.57,33.71)..controls(59.06,32.46)and(55.89,31.8)..(52.52,29.9)..controls(49.16,28.0)and(45.59,24.87)..(40.35,22.74)..controls(35.12,20.61)and(28.22,19.49)..(24.78,18.92)..controls(21.34,18.35)and(21.36,18.32)..(23.06,19.07)..controls(24.76,19.81)and(28.14,21.31)..(31.05,22.68)--cycle;
\path[fill=pwDoorAny] (14.98,34.46)..controls(12.72,31.55)and(11.55,27.14)..(12.97,24.28)..controls(14.38,21.41)and(18.38,20.07)..(20.38,19.41)..controls(22.38,18.74)and(22.38,18.74)..(23.44,19.11)..controls(24.49,19.48)and(26.61,20.23)..(26.86,23.8)..controls(27.12,27.38)and(25.52,33.78)..(23.04,36.28)..controls(20.57,38.77)and(17.23,37.36)..(14.98,34.46)--cycle;
\path[fill=pwZone] (61.89,31.02)..controls(61.14,28.3)and(59.87,23.24)..(57.04,19.41)..controls(54.21,15.58)and(49.82,12.99)..(47.32,11.12)..controls(44.82,9.24)and(44.21,8.07)..(43.82,7.49)..controls(43.43,6.92)and(43.26,6.94)..(43.65,6.29)..controls(44.04,5.65)and(44.98,4.34)..(48.13,3.95)..controls(51.27,3.55)and(56.62,4.07)..(60.68,4.33)..controls(64.74,4.58)and(67.52,4.56)..(69.1,4.89)..controls(70.68,5.21)and(71.06,5.88)..(71.14,8.49)..controls(71.22,11.1)and(71.0,15.65)..(72.62,19.27)..controls(74.24,22.89)and(77.72,25.58)..(79.28,27.79)..controls(80.85,30.01)and(80.5,31.74)..(80.52,33.17)..controls(80.53,34.6)and(80.92,35.74)..(78.14,36.35)..controls(75.36,36.97)and(69.43,37.07)..(66.39,36.67)..controls(63.36,36.28)and(63.22,35.39)..(63.04,34.75)..controls(62.86,34.12)and(62.64,33.75)..(61.89,31.02)--cycle;
\path[fill=pwSeq] (32.84,35.07)..controls(34.52,35.34)and(35.11,34.42)..(35.86,32.99)..controls(36.61,31.56)and(37.51,29.62)..(36.84,28.04)..controls(36.18,26.45)and(33.94,25.21)..(31.81,25.91)..controls(29.68,26.6)and(27.66,29.23)..(28.03,31.28)..controls(28.4,33.33)and(31.16,34.8)..(32.84,35.07)--cycle;
\draw[ipeheavier] (21.41,18.84)..controls(33.86,36.43)and(53.32,39.74)..(79.79,28.77);
\path[fill=pwCrossFill] (43.9,8.95)..controls(44.32,10.5)and(45.14,13.67)..(46.52,16.85)..controls(47.9,20.03)and(49.86,23.21)..(52.57,26.18)..controls(55.29,29.14)and(58.76,31.88)..(60.53,33.29)..controls(62.3,34.71)and(62.36,34.79)..(62.44,34.84)..controls(62.52,34.89)and(62.61,34.92)..(61.82,32.84)..controls(61.02,30.77)and(59.33,26.6)..(57.59,23.87)..controls(55.85,21.13)and(54.06,19.83)..(51.69,17.35)..controls(49.33,14.87)and(46.38,11.2)..(44.92,9.34)..controls(43.46,7.47)and(43.48,7.4)..(43.9,8.95)--cycle;
\path[fill=pwLock] (62.65,34.75)..controls(58.11,40.91)and(59.46,43.32)..(61.15,44.21)..controls(62.85,45.1)and(64.88,44.47)..(65.35,43.08)..controls(65.83,41.7)and(64.76,39.55)..(62.91,35.14);
\path[fill=pwSeq] (31.86,15.23)..controls(33.62,14.51)and(34.32,14.06)..(36.04,13.21)..controls(37.75,12.36)and(40.49,11.11)..(41.95,9.36)..controls(43.41,7.61)and(43.61,5.35)..(39.99,5.29)..controls(36.37,5.23)and(28.94,7.37)..(25.72,9.84)..controls(22.5,12.32)and(23.49,15.13)..(25.4,16.04)..controls(27.3,16.95)and(30.11,15.95)..(31.86,15.23)--cycle;
\path[fill=pwSeq] (78.91,13.76)..controls(81.17,14.77)and(83.85,16.17)..(85.96,15.8)..controls(88.07,15.42)and(89.61,13.26)..(88.37,10.97)..controls(87.12,8.69)and(83.1,6.29)..(80.07,6.36)..controls(77.04,6.43)and(74.99,8.97)..(74.89,10.55)..controls(74.79,12.14)and(76.64,12.75)..(78.91,13.76)--cycle;
\draw[ipeheavier] (21.49,18.56)..controls(25.49,2.56)and(85.49,2.56)..(89.49,18.56);
\node[pwpole] at (21.72,18.74) {};
\node[ipel] at (9.41,10.84) {$p_{1}$};
\pwdisks{1.8}{70.83/7.69}
\node[ipel] at (21.87,3.2) {${\sf S}_1$};
\node[ipel] at (83.47,3.93) {${\sf S}$};
\pwdisks{1.8}{43.49/7.19}
\node[ipel] at (15.61,25.79) {${\sf D}$};
\node[ipel] at (92.24,12.93) {$p_{2}$};
\pwdisks{1.8}{27.15/26.15}
\node[ipel] at (25.83,35.59) {${\sf S}$};
\pwdisks{1.8}{62.31/34.58,39.1/32.66}
\node[ipel] at (40.41,24.38) {${\sf P}$};
\node[ipel] at (39.4,12.68) {${\sf L}$};
\node[ipel] at (61.03,11.65) {${\sf F}$};
\node[ipel] at (67.47,37.81) {${\sf H}$};
\pwdisks{1.8}{79.93/29.2}
\draw[ipeheavier] (80.28,29.23)--(89.15,18.87);
\node[pwpole] at (89.37,18.92) {};
\path[fill=pwCat] (83.04,32.78)--(84.11,39.99)--(90.25,41.34)--(90.27,35.75)--cycle;
\pwdisks{1.8}{83.14/33.0}
\node[ipel] at (91.52,33.94) {${\sf R}_{1}$};
\draw[ipeheavier] (83.23,32.94)--(80.02,29.16);
\path[fill=pwPencilFill] (143.39,22.05)..controls(146.3,23.42)and(148.74,24.64)..(149.79,26.58)..controls(150.85,28.52)and(150.51,31.17)..(150.42,32.69)..controls(150.32,34.21)and(150.46,34.61)..(154.46,35.31)..controls(158.46,36.01)and(166.32,37.01)..(170.31,36.59)..controls(174.31,36.17)and(174.44,34.33)..(172.92,33.08)..controls(171.4,31.83)and(168.23,31.18)..(164.86,29.28)..controls(161.5,27.38)and(157.93,24.24)..(152.69,22.11)..controls(147.46,19.98)and(140.56,18.86)..(137.12,18.29)..controls(133.69,17.72)and(133.7,17.7)..(135.4,18.44)..controls(137.1,19.18)and(140.48,20.69)..(143.39,22.05)--cycle;
\path[fill=pwDoorAny] (126.97,33.75)..controls(124.72,30.84)and(123.55,26.44)..(124.96,23.57)..controls(126.38,20.7)and(130.38,19.36)..(132.38,18.7)..controls(134.38,18.03)and(134.38,18.03)..(135.43,18.4)..controls(136.49,18.78)and(138.6,19.52)..(138.86,23.09)..controls(139.11,26.67)and(137.51,33.07)..(135.04,35.57)..controls(132.57,38.06)and(129.23,36.65)..(126.97,33.75)--cycle;
\path[fill=pwZone] (173.88,30.31)..controls(173.14,27.59)and(171.86,22.53)..(169.03,18.7)..controls(166.2,14.87)and(161.82,12.28)..(159.32,10.41)..controls(156.82,8.53)and(156.2,7.36)..(155.82,6.78)..controls(155.43,6.21)and(155.26,6.23)..(155.65,5.58)..controls(156.04,4.94)and(156.98,3.63)..(160.13,3.24)..controls(163.27,2.84)and(168.62,3.36)..(172.68,3.62)..controls(176.74,3.87)and(179.51,3.86)..(181.09,4.18)..controls(182.67,4.51)and(183.06,5.17)..(183.14,7.78)..controls(183.22,10.39)and(182.99,14.94)..(184.62,18.56)..controls(186.24,22.18)and(189.72,24.87)..(191.35,27.57)..controls(192.98,30.27)and(192.76,32.96)..(191.65,34.06)..controls(190.53,35.15)and(188.52,34.63)..(185.68,34.76)..controls(182.83,34.89)and(179.16,35.68)..(177.26,35.62)..controls(175.35,35.57)and(175.22,34.68)..(175.04,34.05)..controls(174.86,33.41)and(174.63,33.04)..(173.88,30.31)--cycle;
\path[fill=pwSeq] (144.84,34.36)..controls(146.52,34.64)and(147.11,33.71)..(147.85,32.28)..controls(148.6,30.85)and(149.51,28.91)..(148.84,27.33)..controls(148.17,25.74)and(145.93,24.51)..(143.8,25.2)..controls(141.67,25.89)and(139.65,28.52)..(140.03,30.57)..controls(140.4,32.62)and(143.16,34.09)..(144.84,34.36)--cycle;
\draw[ipeheavier] (133.41,18.13)..controls(145.86,35.72)and(165.32,39.03)..(191.79,28.06);
\path[fill=pwCrossFill] (155.9,8.24)..controls(156.32,9.79)and(157.13,12.96)..(158.52,16.14)..controls(159.9,19.32)and(161.85,22.5)..(164.57,25.47)..controls(167.28,28.43)and(170.76,31.17)..(172.53,32.59)..controls(174.29,34.0)and(174.36,34.08)..(174.44,34.13)..controls(174.51,34.18)and(174.61,34.21)..(173.81,32.13)..controls(173.02,30.06)and(171.33,25.9)..(169.59,23.16)..controls(167.85,20.43)and(166.06,19.12)..(163.69,16.64)..controls(161.32,14.16)and(158.38,10.5)..(156.92,8.63)..controls(155.45,6.76)and(155.48,6.69)..(155.9,8.24)--cycle;
\path[fill=pwLock] (174.64,34.04)..controls(170.11,40.2)and(171.46,42.61)..(173.15,43.5)..controls(174.84,44.39)and(176.87,43.76)..(177.35,42.38)..controls(177.83,40.99)and(176.75,38.84)..(174.9,34.43);
\path[fill=pwSeq] (143.86,14.52)..controls(145.62,13.8)and(146.32,13.35)..(148.03,12.5)..controls(149.75,11.65)and(152.48,10.4)..(153.95,8.65)..controls(155.41,6.9)and(155.6,4.64)..(151.99,4.58)..controls(148.37,4.52)and(140.94,6.66)..(137.72,9.13)..controls(134.5,11.61)and(135.49,14.42)..(137.39,15.33)..controls(139.29,16.24)and(142.11,15.25)..(143.86,14.52)--cycle;
\path[fill=pwSeq] (190.9,13.05)..controls(193.17,14.06)and(195.85,15.46)..(197.96,15.09)..controls(200.07,14.71)and(201.6,12.55)..(200.36,10.27)..controls(199.12,7.98)and(195.1,5.58)..(192.07,5.65)..controls(189.03,5.72)and(186.99,8.26)..(186.89,9.85)..controls(186.79,11.43)and(188.64,12.04)..(190.9,13.05)--cycle;
\draw[ipeheavier] (133.49,17.85)..controls(137.49,1.85)and(197.49,1.85)..(201.49,17.85);
\node[pwpole] at (133.71,18.03) {};
\node[ipel] at (121.41,10.13) {$p_{1}$};
\pwdisks{1.8}{182.83/6.98}
\node[ipel] at (133.86,2.49) {${\sf S}_1$};
\node[ipel] at (195.47,3.22) {${\sf S}$};
\pwdisks{1.8}{155.48/6.48}
\node[ipel] at (127.6,25.08) {${\sf D}$};
\node[ipel] at (204.24,12.22) {$p_{2}$};
\pwdisks{1.8}{139.14/25.44}
\node[ipel] at (137.83,34.88) {${\sf S}$};
\pwdisks{1.8}{174.3/33.87,151.09/31.95}
\node[ipel] at (152.41,23.67) {${\sf P}$};
\node[ipel] at (151.4,11.97) {${\sf L}$};
\node[ipel] at (173.03,10.94) {${\sf F}$};
\node[ipel] at (179.47,37.1) {${\sf H}$};
\path[fill=pwCat] (195.03,32.07)--(196.11,39.28)--(202.25,40.64)--(202.27,35.04)--cycle;
\pwdisks{1.8}{195.14/32.29}
\node[ipel] at (203.52,33.24) {${\sf R}_{1}$};
\node[ipel] at (205.68,24.31) {$x$};
\draw[ipeheavier] (192.28,28.52)--(202.7,27.64)--(201.14,18.16);
\pwdisks{1.8}{202.55/27.47}
\node[pwpole] at (201.37,18.21) {};
\pwdisks{1.8}{191.92/28.49}
\draw[ipeheavier] (195.35,32.36)--(192.17,28.62);}
\pwdeffig{IB22bix}{%
\useasboundingbox (0,0) rectangle (209.43,52.4);
\path[fill=pwLock] (79.34,27.18)..controls(74.8,33.35)and(76.15,35.76)..(77.85,36.65)..controls(79.54,37.54)and(81.57,36.91)..(82.05,35.52)..controls(82.52,34.13)and(81.45,31.98)..(79.6,27.58);
\path[fill=pwPencilFill] (25.89,24.26)..controls(28.8,25.63)and(31.24,26.85)..(32.29,28.79)..controls(33.34,30.73)and(33.01,33.38)..(32.91,34.9)..controls(32.82,36.42)and(32.96,36.82)..(36.96,37.52)..controls(40.96,38.22)and(48.82,39.22)..(52.81,38.8)..controls(56.81,38.38)and(56.93,36.54)..(55.41,35.29)..controls(53.89,34.04)and(50.73,33.38)..(47.36,31.49)..controls(43.99,29.59)and(40.43,26.45)..(35.19,24.32)..controls(29.96,22.19)and(23.06,21.07)..(19.62,20.5)..controls(16.18,19.93)and(16.2,19.91)..(17.9,20.65)..controls(19.6,21.39)and(22.98,22.9)..(25.89,24.26)--cycle;
\path[fill=pwCrossFill] (38.61,10.59)..controls(39.02,12.14)and(39.84,15.31)..(41.23,18.49)..controls(42.61,21.67)and(44.56,24.85)..(47.28,27.82)..controls(49.99,30.78)and(53.47,33.52)..(55.24,34.93)..controls(57,36.35)and(57.07,36.43)..(57.14,36.48)..controls(57.22,36.53)and(57.32,36.56)..(56.52,34.48)..controls(55.73,32.41)and(54.04,28.24)..(52.3,25.51)..controls(50.56,22.77)and(48.77,21.47)..(46.4,18.99)..controls(44.03,16.51)and(41.09,12.84)..(39.62,10.98)..controls(38.16,9.11)and(38.19,9.04)..(38.61,10.59)--cycle;
\path[fill=pwLock] (57.35,36.39)..controls(52.82,42.55)and(54.17,44.96)..(55.86,45.85)..controls(57.55,46.74)and(59.58,46.11)..(60.06,44.72)..controls(60.54,43.34)and(59.46,41.19)..(57.61,36.78);
\path[fill=pwSeq] (27.55,36.71)..controls(29.22,36.98)and(29.82,36.06)..(30.56,34.63)..controls(31.31,33.2)and(32.22,31.26)..(31.55,29.68)..controls(30.88,28.09)and(28.64,26.85)..(26.51,27.55)..controls(24.38,28.24)and(22.36,30.87)..(22.74,32.92)..controls(23.11,34.97)and(25.87,36.44)..(27.55,36.71)--cycle;
\path[fill=pwDoor] (5.67,38.76)..controls(3.41,35.85)and(4.25,30.12)..(6.67,26.58)..controls(9.09,23.05)and(13.09,21.71)..(15.09,21.05)..controls(17.09,20.38)and(17.09,20.38)..(18.14,20.75)..controls(19.2,21.12)and(21.31,21.87)..(21.57,25.44)..controls(21.82,29.02)and(20.22,35.42)..(16.75,38.58)..controls(13.27,41.74)and(7.92,41.66)..(5.67,38.76)--cycle;
\path[fill=pwZone] (56.59,32.66)..controls(55.84,29.94)and(54.57,24.88)..(51.74,21.05)..controls(48.91,17.22)and(44.53,14.63)..(42.03,12.76)..controls(39.53,10.88)and(38.91,9.71)..(38.52,9.13)..controls(38.13,8.56)and(37.97,8.58)..(38.36,7.93)..controls(38.75,7.29)and(39.69,5.98)..(42.84,5.59)..controls(45.98,5.19)and(51.33,5.71)..(55.39,5.97)..controls(59.45,6.22)and(62.22,6.2)..(63.8,6.53)..controls(65.38,6.85)and(65.77,7.52)..(65.85,10.13)..controls(65.93,12.74)and(65.7,17.29)..(65.83,21.59)..controls(65.95,25.88)and(66.43,29.93)..(66.78,32.36)..controls(67.13,34.79)and(67.34,35.6)..(65.89,36.41)..controls(64.44,37.22)and(61.32,38.01)..(59.69,37.97)..controls(58.06,37.92)and(57.93,37.03)..(57.75,36.39)..controls(57.56,35.76)and(57.34,35.38)..(56.59,32.66)--cycle;
\path[fill=pwSeq] (26.57,16.87)..controls(28.33,16.15)and(29.03,15.7)..(30.74,14.85)..controls(32.46,14)and(35.19,12.75)..(36.66,11)..controls(38.12,9.25)and(38.31,6.99)..(34.69,6.93)..controls(31.08,6.87)and(23.65,9.01)..(20.43,11.48)..controls(17.21,13.96)and(18.2,16.77)..(20.1,17.68)..controls(22,18.59)and(24.81,17.59)..(26.57,16.87)--cycle;
\path[fill=pwSeq] (73.61,15.4)..controls(75.88,16.41)and(78.56,17.81)..(80.67,17.43)..controls(82.78,17.06)and(84.31,14.9)..(83.07,12.61)..controls(81.83,10.33)and(77.81,7.93)..(74.78,8)..controls(71.74,8.07)and(69.7,10.61)..(69.6,12.19)..controls(69.5,13.77)and(71.35,14.39)..(73.61,15.4)--cycle;
\draw[ipeheavier] (16.2,20.2)..controls(20.2,4.2)and(80.2,4.2)..(84.2,20.2);
\draw[ipeheavier] (16.12,20.48)..controls(28.2,44.2)and(76.2,40.2)..(84.2,20.2);
\node[pwpole] at (16.42,20.38) {};
\node[pwpole] at (84.07,20.56) {};
\node[ipel] at (4.12,12.48) {$p_{1}$};
\pwdisks{1.8}{65.54/9.33}
\node[ipel] at (16.57,4.84) {${\sf S}_1$};
\node[ipel] at (78.18,5.57) {${\sf S}$};
\pwdisks{1.8}{38.19/8.83}
\node[ipel] at (86.95,14.57) {$p_{2}$};
\pwdisks{1.8}{21.85/27.79}
\node[ipel] at (20.54,37.23) {${\sf S}$};
\pwdisks{1.8}{57.01/36.22,67.14/34.01,33.8/34.3}
\node[ipel] at (35.12,26.02) {${\sf P}$};
\node[ipel] at (34.11,14.32) {${\sf L}$};
\node[ipel] at (55.74,13.29) {${\sf F}$};
\node[ipel] at (61.45,41.36) {${\sf H}$};
\node[ipel] at (6.71,28.31) {${\sf D}^*$};
\pwdisks{1.8}{79.43/27.01}
\path[fill=pwPencilFill] (137.89,24.26)..controls(140.8,25.63)and(143.24,26.85)..(144.29,28.79)..controls(145.34,30.73)and(145.01,33.38)..(144.91,34.9)..controls(144.82,36.42)and(144.96,36.82)..(148.96,37.52)..controls(152.96,38.22)and(160.82,39.22)..(164.81,38.8)..controls(168.81,38.38)and(168.93,36.54)..(167.41,35.29)..controls(165.89,34.04)and(162.73,33.38)..(159.36,31.49)..controls(155.99,29.59)and(152.43,26.45)..(147.19,24.32)..controls(141.96,22.19)and(135.06,21.07)..(131.62,20.5)..controls(128.18,19.93)and(128.2,19.91)..(129.9,20.65)..controls(131.6,21.39)and(134.98,22.9)..(137.89,24.26)--cycle;
\path[fill=pwSeq] (186.01,34.5)..controls(189.11,33.38)and(194.64,30.57)..(195.93,28.03)..controls(197.21,25.49)and(194.24,23.21)..(190.8,23.3)..controls(187.37,23.39)and(183.47,25.85)..(181.86,28.11)..controls(180.25,30.37)and(180.92,32.45)..(181.59,33.76)..controls(182.25,35.07)and(182.91,35.63)..(186.01,34.5)--cycle;
\path[fill=pwCrossFill] (150.61,10.59)..controls(151.02,12.14)and(151.84,15.31)..(153.23,18.49)..controls(154.61,21.67)and(156.56,24.85)..(159.28,27.82)..controls(161.99,30.78)and(165.47,33.52)..(167.24,34.93)..controls(169,36.35)and(169.07,36.43)..(169.14,36.48)..controls(169.22,36.53)and(169.32,36.56)..(168.52,34.48)..controls(167.73,32.41)and(166.04,28.24)..(164.3,25.51)..controls(162.56,22.77)and(160.77,21.47)..(158.4,18.99)..controls(156.03,16.51)and(153.09,12.84)..(151.62,10.98)..controls(150.16,9.11)and(150.19,9.04)..(150.61,10.59)--cycle;
\path[fill=pwLock] (169.35,36.39)..controls(164.82,42.55)and(166.17,44.96)..(167.86,45.85)..controls(169.55,46.74)and(171.58,46.11)..(172.06,44.72)..controls(172.54,43.34)and(171.46,41.19)..(169.61,36.78);
\path[fill=pwSeq] (139.55,36.71)..controls(141.22,36.98)and(141.82,36.06)..(142.56,34.63)..controls(143.31,33.2)and(144.22,31.26)..(143.55,29.68)..controls(142.88,28.09)and(140.64,26.85)..(138.51,27.55)..controls(136.38,28.24)and(134.36,30.87)..(134.74,32.92)..controls(135.11,34.97)and(137.87,36.44)..(139.55,36.71)--cycle;
\path[fill=pwDoor] (117.67,38.76)..controls(115.41,35.85)and(116.25,30.12)..(118.67,26.58)..controls(121.09,23.05)and(125.09,21.71)..(127.09,21.05)..controls(129.09,20.38)and(129.09,20.38)..(130.14,20.75)..controls(131.2,21.12)and(133.31,21.87)..(133.57,25.44)..controls(133.82,29.02)and(132.22,35.42)..(128.75,38.58)..controls(125.27,41.74)and(119.92,41.66)..(117.67,38.76)--cycle;
\path[fill=pwZone] (168.59,32.66)..controls(167.84,29.94)and(166.57,24.88)..(163.74,21.05)..controls(160.91,17.22)and(156.53,14.63)..(154.03,12.76)..controls(151.53,10.88)and(150.91,9.71)..(150.52,9.13)..controls(150.13,8.56)and(149.97,8.58)..(150.36,7.93)..controls(150.75,7.29)and(151.69,5.98)..(154.84,5.59)..controls(157.98,5.19)and(163.33,5.71)..(167.39,5.97)..controls(171.45,6.22)and(174.22,6.2)..(175.8,6.53)..controls(177.38,6.85)and(177.77,7.52)..(177.85,10.13)..controls(177.93,12.74)and(177.7,17.29)..(177.83,21.59)..controls(177.95,25.88)and(178.43,29.93)..(178.78,32.36)..controls(179.13,34.79)and(179.34,35.6)..(177.89,36.41)..controls(176.44,37.22)and(173.32,38.01)..(171.69,37.97)..controls(170.06,37.92)and(169.93,37.03)..(169.75,36.39)..controls(169.56,35.76)and(169.34,35.38)..(168.59,32.66)--cycle;
\path[fill=pwSeq] (138.57,16.87)..controls(140.33,16.15)and(141.03,15.7)..(142.74,14.85)..controls(144.46,14)and(147.19,12.75)..(148.66,11)..controls(150.12,9.25)and(150.31,6.99)..(146.69,6.93)..controls(143.08,6.87)and(135.65,9.01)..(132.43,11.48)..controls(129.21,13.96)and(130.2,16.77)..(132.1,17.68)..controls(134,18.59)and(136.81,17.59)..(138.57,16.87)--cycle;
\path[fill=pwSeq] (185.61,15.4)..controls(187.88,16.41)and(190.56,17.81)..(192.67,17.43)..controls(194.78,17.06)and(196.31,14.9)..(195.07,12.61)..controls(193.83,10.33)and(189.81,7.93)..(186.78,8)..controls(183.74,8.07)and(181.7,10.61)..(181.6,12.19)..controls(181.5,13.77)and(183.35,14.39)..(185.61,15.4)--cycle;
\draw[ipeheavier] (128.2,20.2)..controls(132.2,4.2)and(192.2,4.2)..(196.2,20.2);
\draw[ipeheavier] (128.12,20.48)..controls(140.2,44.2)and(188.2,40.2)..(196.2,20.2);
\node[pwpole] at (128.42,20.38) {};
\node[pwpole] at (196.07,20.56) {};
\node[ipel] at (116.12,12.48) {$p_{1}$};
\pwdisks{1.8}{177.54/9.33}
\node[ipel] at (128.57,4.84) {${\sf S}_1$};
\node[ipel] at (190.18,5.57) {${\sf S}$};
\pwdisks{1.8}{150.19/8.83}
\node[ipel] at (198.95,14.57) {$p_{2}$};
\pwdisks{1.8}{133.85/27.79}
\node[ipel] at (132.54,37.23) {${\sf S}$};
\pwdisks{1.8}{169.01/36.22,179.14/34.01,145.8/34.3}
\node[ipel] at (147.12,26.02) {${\sf P}$};
\node[ipel] at (146.11,14.32) {${\sf L}$};
\node[ipel] at (167.74,13.29) {${\sf F}$};
\node[ipel] at (118.71,28.31) {${\sf D}^*$};
\pwdisks{1.8}{191.43/27.01}
\node[ipel] at (189.81,34.03) {${\sf S}_{2}$};
\pwdisks{1.8}{186.21/31.11}
\node[ipel] at (85.18,33.54) {${\sf H}_{1}$};
\node[ipel] at (173.45,41.36) {${\sf H}$};}
\pwdeffig{IB22bixx}{%
\useasboundingbox (0,0) rectangle (112.85,49.3);
\path[fill=pwPencilFill] (26.52,22.44)..controls(29.43,23.81)and(31.86,25.03)..(32.92,26.97)..controls(33.97,28.91)and(33.64,31.55)..(33.54,33.08)..controls(33.44,34.6)and(33.58,35)..(37.58,35.7)..controls(41.58,36.4)and(49.44,37.39)..(53.44,36.98)..controls(57.43,36.56)and(57.56,34.72)..(56.04,33.47)..controls(54.52,32.22)and(51.36,31.56)..(47.99,29.67)..controls(44.62,27.77)and(41.05,24.63)..(35.82,22.5)..controls(30.59,20.37)and(23.69,19.25)..(20.25,18.68)..controls(16.81,18.11)and(16.83,18.09)..(18.53,18.83)..controls(20.23,19.57)and(23.61,21.08)..(26.52,22.44)--cycle;
\path[fill=pwDoorAny] (7.19,35.48)..controls(4.94,32.57)and(5.24,27.49)..(7.39,24.29)..controls(9.55,21.08)and(13.55,19.75)..(15.55,19.08)..controls(17.55,18.42)and(17.55,18.42)..(18.6,18.79)..controls(19.66,19.16)and(21.77,19.91)..(22.03,23.48)..controls(22.28,27.05)and(20.68,33.46)..(17.47,36.29)..controls(14.26,39.12)and(9.45,38.38)..(7.19,35.48)--cycle;
\path[fill=pwZone] (57.05,30.7)..controls(56.3,27.98)and(55.03,22.91)..(52.2,19.09)..controls(49.37,15.26)and(44.99,12.67)..(42.49,10.79)..controls(39.99,8.91)and(39.37,7.75)..(38.98,7.17)..controls(38.59,6.6)and(38.43,6.62)..(38.82,5.97)..controls(39.21,5.33)and(40.15,4.02)..(43.29,3.62)..controls(46.44,3.23)and(51.79,3.75)..(55.85,4)..controls(59.91,4.26)and(62.68,4.24)..(64.26,4.57)..controls(65.84,4.89)and(66.23,5.56)..(66.31,8.17)..controls(66.39,10.77)and(66.16,15.33)..(66.29,19.62)..controls(66.41,23.92)and(66.89,27.96)..(67.24,30.39)..controls(67.58,32.82)and(67.8,33.64)..(66.35,34.45)..controls(64.9,35.26)and(61.78,36.05)..(60.15,36)..controls(58.52,35.96)and(58.38,35.07)..(58.2,34.43)..controls(58.02,33.8)and(57.8,33.42)..(57.05,30.7)--cycle;
\path[fill=pwDoor] (80.82,27.14)..controls(79.31,24.3)and(79.37,24.24)..(80.08,23.11)..controls(80.8,21.99)and(82.16,19.8)..(83.12,18.79)..controls(84.08,17.79)and(84.63,17.97)..(87.62,18.99)..controls(90.61,20.02)and(96.03,21.89)..(96.58,25.73)..controls(97.14,29.58)and(92.82,35.4)..(89.12,35.5)..controls(85.41,35.6)and(82.33,29.98)..(80.82,27.14)--cycle;
\path[fill=pwSeq] (73.38,33.54)..controls(74.99,33.13)and(77.55,31.77)..(78.03,29.84)..controls(78.5,27.91)and(76.89,25.42)..(74.94,24.8)..controls(72.99,24.17)and(70.71,25.4)..(69.91,27.05)..controls(69.1,28.7)and(69.78,30.77)..(70.44,32.08)..controls(71.11,33.39)and(71.76,33.95)..(73.38,33.54)--cycle;
\path[fill=pwSeq] (28.01,34.75)..controls(29.68,35.02)and(30.27,34.09)..(31.02,32.66)..controls(31.77,31.23)and(32.68,29.3)..(32.01,27.71)..controls(31.34,26.13)and(29.1,24.89)..(26.97,25.59)..controls(24.84,26.28)and(22.82,28.91)..(23.19,30.96)..controls(23.57,33)and(26.33,34.48)..(28.01,34.75)--cycle;
\draw[ipeheavier] (16.58,18.52)..controls(28.66,42.24)and(76.66,38.24)..(84.66,18.24);
\path[fill=pwCrossFill] (39.06,8.63)..controls(39.48,10.18)and(40.3,13.35)..(41.68,16.53)..controls(43.07,19.7)and(45.02,22.89)..(47.74,25.85)..controls(50.45,28.82)and(53.93,31.56)..(55.69,32.97)..controls(57.46,34.38)and(57.52,34.46)..(57.6,34.52)..controls(57.68,34.57)and(57.78,34.59)..(56.98,32.52)..controls(56.19,30.45)and(54.5,26.28)..(52.76,23.55)..controls(51.02,20.81)and(49.23,19.51)..(46.86,17.03)..controls(44.49,14.54)and(41.54,10.88)..(40.08,9.01)..controls(38.62,7.15)and(38.64,7.07)..(39.06,8.63)--cycle;
\path[fill=pwLock] (57.81,34.42)..controls(53.28,40.59)and(54.63,43)..(56.32,43.89)..controls(58.01,44.78)and(60.04,44.15)..(60.52,42.76)..controls(61,41.37)and(59.92,39.22)..(58.07,34.82);
\path[fill=pwSeq] (27.03,14.91)..controls(28.79,14.19)and(29.49,13.73)..(31.2,12.88)..controls(32.92,12.03)and(35.65,10.79)..(37.12,9.04)..controls(38.58,7.29)and(38.77,5.03)..(35.15,4.97)..controls(31.54,4.91)and(24.1,7.05)..(20.89,9.52)..controls(17.67,11.99)and(18.66,14.81)..(20.56,15.72)..controls(22.46,16.62)and(25.27,15.63)..(27.03,14.91)--cycle;
\path[fill=pwSeq] (74.07,13.44)..controls(76.34,14.45)and(79.02,15.85)..(81.13,15.47)..controls(83.24,15.09)and(84.77,12.93)..(83.53,10.65)..controls(82.29,8.37)and(78.27,5.96)..(75.24,6.03)..controls(72.2,6.1)and(70.16,8.65)..(70.06,10.23)..controls(69.96,11.81)and(71.8,12.43)..(74.07,13.44)--cycle;
\draw[ipeheavier] (16.66,18.24)..controls(20.66,2.24)and(80.66,2.24)..(84.66,18.24);
\node[pwpole] at (16.88,18.41) {};
\node[pwpole] at (84.53,18.60) {};
\node[ipel] at (4.58,10.52) {$p_{1}$};
\pwdisks{1.8}{66/7.36}
\node[ipel] at (17.03,2.88) {${\sf S}_1$};
\node[ipel] at (78.64,3.61) {${\sf S}$};
\pwdisks{1.8}{38.65/6.86}
\node[ipel] at (87.41,12.61) {$p_{2}$};
\node[ipel] at (73.87,33.61) {${\sf S}$};
\pwdisks{1.8}{22.31/25.83}
\node[ipel] at (21,35.27) {${\sf S}$};
\pwdisks{1.8}{57.47/34.26,34.26/32.34}
\node[ipel] at (35.57,24.06) {${\sf P}$};
\node[ipel] at (34.57,12.36) {${\sf L}$};
\node[ipel] at (56.2,11.33) {${\sf F}$};
\pwdisks{1.8}{67.14/32.3}
\node[ipel] at (84.76,22.73) {${\sf D}^*$};
\pwdisks{1.8}{80.14/25.11}
\node[ipel] at (61.49,38.77) {${\sf H}$};
\node[ipel] at (8.03,26.46) {${\sf D}$};}
\pwdeffig{IB22ci}{%
\useasboundingbox (0,0) rectangle (112.85,55.27);
\path[fill=pwDoor] (18.57,41.17)..controls(15.88,38.09)and(14.71,33.69)..(16.12,30.82)..controls(17.54,27.95)and(21.54,26.62)..(23.54,25.95)..controls(25.54,25.28)and(25.54,25.28)..(27.3,26.24)..controls(29.07,27.2)and(32.6,29.11)..(33.3,32.86)..controls(33.99,36.6)and(31.85,42.17)..(28.67,44.08)..controls(25.49,46)and(21.27,44.25)..(18.57,41.17)--cycle;
\path[fill=pwSeq] (40.87,44.22)..controls(43.64,45.11)and(46.41,45.42)..(48.46,44.65)..controls(50.51,43.88)and(51.85,42.04)..(50.09,39.83)..controls(48.34,37.63)and(43.49,35.07)..(40.05,35.1)..controls(36.62,35.14)and(34.6,37.76)..(34.97,39.81)..controls(35.35,41.86)and(38.11,43.33)..(40.87,44.22)--cycle;
\path[fill=pwZone] (52.41,38.79)..controls(52.94,35.98)and(53.91,30.37)..(53.35,26.27)..controls(52.79,22.16)and(50.69,19.56)..(49.34,17.67)..controls(47.98,15.78)and(47.36,14.61)..(46.98,14.04)..controls(46.59,13.46)and(46.42,13.48)..(46.81,12.84)..controls(47.2,12.19)and(48.14,10.88)..(50.78,10.35)..controls(53.42,9.82)and(57.76,10.07)..(60.2,10.72)..controls(62.65,11.37)and(63.22,12.43)..(63.8,13.47)..controls(64.37,14.5)and(64.97,15.52)..(65.79,17.85)..controls(66.61,20.18)and(67.66,23.81)..(69.16,26.98)..controls(70.67,30.15)and(72.63,32.85)..(73.52,34.94)..controls(74.41,37.02)and(74.23,38.49)..(74.11,39.35)..controls(73.99,40.22)and(73.93,40.47)..(73.95,40.91)..controls(73.96,41.35)and(74.05,41.99)..(70.65,42.66)..controls(67.25,43.32)and(60.36,44.02)..(56.63,43.86)..controls(52.89,43.69)and(52.31,42.66)..(52.06,42.14)..controls(51.81,41.62)and(51.88,41.6)..(52.41,38.79)--cycle;
\path[fill=pwSeq] (35.02,21.77)..controls(36.78,21.05)and(37.48,20.6)..(39.19,19.75)..controls(40.91,18.9)and(43.64,17.65)..(45.11,15.9)..controls(46.57,14.15)and(46.76,11.89)..(43.15,11.84)..controls(39.53,11.78)and(32.1,13.91)..(28.88,16.39)..controls(25.66,18.86)and(26.65,21.67)..(28.55,22.58)..controls(30.45,23.49)and(33.27,22.5)..(35.02,21.77)--cycle;
\path[fill=pwCrossFill] (45.84,15.48)..controls(45.05,17.02)and(43.43,20.18)..(42.66,23.03)..controls(41.88,25.88)and(41.95,28.43)..(43.76,31.39)..controls(45.57,34.35)and(49.12,37.72)..(50.86,39.45)..controls(52.61,41.18)and(52.54,41.26)..(52.44,41.28)..controls(52.34,41.31)and(52.2,41.27)..(51.85,39.34)..controls(51.49,37.42)and(50.91,33.6)..(50.36,30.39)..controls(49.81,27.18)and(49.3,24.58)..(48.67,21.96)..controls(48.05,19.34)and(47.32,16.71)..(46.97,15.36)..controls(46.61,14.01)and(46.64,13.94)..(45.84,15.48)--cycle;
\path[fill=pwSeq] (84.28,38.96)..controls(87.01,37.38)and(90.93,34.24)..(91.66,31.86)..controls(92.39,29.48)and(89.93,27.86)..(87.09,28.5)..controls(84.25,29.13)and(81.04,32.02)..(79.54,34.42)..controls(78.04,36.81)and(78.26,38.71)..(79.13,39.64)..controls(80.01,40.57)and(81.54,40.54)..(84.28,38.96)--cycle;
\path[fill=pwSeq] (85.28,19.05)..controls(85.99,19.26)and(86.96,18.74)..(87.82,17.37)..controls(88.69,15.99)and(89.45,13.75)..(89.04,12.6)..controls(88.64,11.46)and(87.08,11.4)..(85.99,12.31)..controls(84.91,13.23)and(84.3,15.11)..(84.22,16.52)..controls(84.14,17.92)and(84.58,18.85)..(85.28,19.05)--cycle;
\path[fill=pwDoorTrivial] (93.96,24.85)..controls(90.3,24.87)and(88.27,22.25)..(89.37,19.39)..controls(90.46,16.54)and(94.7,13.46)..(97.13,11.9)..controls(99.56,10.34)and(100.19,10.31)..(101.31,10.85)..controls(102.43,11.39)and(104.03,12.51)..(105.26,14.04)..controls(106.49,15.58)and(107.35,17.54)..(105.13,19.85)..controls(102.91,22.16)and(97.62,24.82)..(93.96,24.85)--cycle;
\path[fill=pwSeq] (70.51,16.9)..controls(71.86,17.01)and(72.48,17.04)..(73.05,16.08)..controls(73.62,15.12)and(74.13,13.18)..(72.83,12.03)..controls(71.53,10.88)and(68.41,10.53)..(66.81,11.39)..controls(65.21,12.25)and(65.12,14.32)..(66.11,15.46)..controls(67.1,16.59)and(69.17,16.79)..(70.51,16.9)--cycle;
\path[fill=pwLock] (76.16,15.15)..controls(80.48,8.84)and(79.04,6.47)..(77.53,5.8)..controls(76.02,5.12)and(74.44,6.12)..(73.9,7.45)..controls(73.37,8.78)and(73.88,10.43)..(75.88,14.77);
\path[fill=pwPencilFill] (74.62,22.15)..controls(74.39,19.84)and(74.95,17.25)..(75.45,15.64)..controls(75.94,14.04)and(76.37,13.42)..(77.64,13.32)..controls(78.92,13.23)and(81.04,13.65)..(81.86,14.89)..controls(82.67,16.12)and(82.18,18.17)..(82.31,19.51)..controls(82.44,20.85)and(83.2,21.48)..(85.16,22.31)..controls(87.12,23.13)and(90.28,24.15)..(91.73,24.76)..controls(93.18,25.37)and(92.92,25.57)..(90.16,26.11)..controls(87.4,26.66)and(82.16,27.56)..(79.02,27)..controls(75.88,26.45)and(74.85,24.45)..(74.62,22.15)--cycle;
\draw[ipeheavier] (24.65,25.1)..controls(28.65,9.1)and(88.65,9.1)..(92.65,25.1);
\draw[ipeheavier] (24.57,25.38)..controls(36.65,49.1)and(84.65,45.1)..(92.65,25.1);
\node[pwpole] at (24.87,25.28) {};
\node[pwpole] at (92.53,25.46) {};
\node[ipel] at (12.57,17.38) {$p_{1}$};
\node[ipel] at (95.69,29.53) {$p_{2}$};
\pwdisks{1.8}{74.46/39.33}
\node[ipel] at (25.02,9.74) {${\sf S}_1$};
\node[ipel] at (56.27,24.3) {${\sf F}$};
\node[ipel] at (83.72,38.76) {${\sf S}$};
\node[ipel] at (36.01,23.57) {${\sf L}$};
\pwdisks{1.8}{51.76/41.08}
\node[ipel] at (33.71,47.34) {${\sf S}_1$};
\pwdisks{1.8}{33.45/35.34,46.64/13.73}
\node[ipel] at (18.76,32.33) {${\sf D}^*$};
\pwdisks{1.8}{63.81/13.29}
\pwdisks{1.8}{76.08/14.81,81.91/16.38,89.09/19.7}
\node[ipel] at (66.5,3.4) {${\sf S}$};
\node[ipel] at (80.19,4.47) {${\sf H}$};
\node[ipel] at (76.61,18.02) {${\sf P}$};
\node[ipel] at (89.51,5.6) {${\sf S}$};
\node[ipel] at (95.14,14.88) {${\sf D}_0$};}
\pwdeffig{IB22cii}{%
\useasboundingbox (0,0) rectangle (112.85,55.27);
\path[fill=pwDoor] (18.57,41.17)..controls(15.88,38.09)and(14.71,33.69)..(16.12,30.82)..controls(17.54,27.95)and(21.54,26.62)..(23.54,25.95)..controls(25.54,25.28)and(25.54,25.28)..(27.3,26.24)..controls(29.07,27.2)and(32.6,29.11)..(33.3,32.86)..controls(33.99,36.6)and(31.85,42.17)..(28.67,44.08)..controls(25.49,46)and(21.27,44.25)..(18.57,41.17)--cycle;
\path[fill=pwSeq] (40.87,44.22)..controls(43.64,45.11)and(46.41,45.42)..(48.46,44.65)..controls(50.51,43.88)and(51.85,42.04)..(50.09,39.83)..controls(48.34,37.63)and(43.49,35.07)..(40.05,35.1)..controls(36.62,35.14)and(34.6,37.76)..(34.97,39.81)..controls(35.35,41.86)and(38.11,43.33)..(40.87,44.22)--cycle;
\path[fill=pwZone] (52.41,38.79)..controls(52.94,35.98)and(53.91,30.37)..(53.35,26.27)..controls(52.79,22.16)and(50.69,19.56)..(49.34,17.67)..controls(47.98,15.78)and(47.36,14.61)..(46.98,14.04)..controls(46.59,13.46)and(46.42,13.48)..(46.81,12.84)..controls(47.2,12.19)and(48.14,10.88)..(50.78,10.35)..controls(53.42,9.82)and(57.76,10.07)..(60.2,10.72)..controls(62.65,11.37)and(63.22,12.43)..(63.8,13.47)..controls(64.37,14.5)and(64.97,15.52)..(65.79,17.85)..controls(66.61,20.18)and(67.66,23.81)..(69.16,26.98)..controls(70.67,30.15)and(72.63,32.85)..(73.52,34.94)..controls(74.41,37.02)and(74.23,38.49)..(74.11,39.35)..controls(73.99,40.22)and(73.93,40.47)..(73.95,40.91)..controls(73.96,41.35)and(74.05,41.99)..(70.65,42.66)..controls(67.25,43.32)and(60.36,44.02)..(56.63,43.86)..controls(52.89,43.69)and(52.31,42.66)..(52.06,42.14)..controls(51.81,41.62)and(51.88,41.6)..(52.41,38.79)--cycle;
\path[fill=pwSeq] (35.02,21.77)..controls(36.78,21.05)and(37.48,20.6)..(39.19,19.75)..controls(40.91,18.9)and(43.64,17.65)..(45.11,15.9)..controls(46.57,14.15)and(46.76,11.89)..(43.15,11.84)..controls(39.53,11.78)and(32.1,13.91)..(28.88,16.39)..controls(25.66,18.86)and(26.65,21.67)..(28.55,22.58)..controls(30.45,23.49)and(33.27,22.5)..(35.02,21.77)--cycle;
\path[fill=pwCrossFill] (45.84,15.48)..controls(45.05,17.02)and(43.43,20.18)..(42.66,23.03)..controls(41.88,25.88)and(41.95,28.43)..(43.76,31.39)..controls(45.57,34.35)and(49.12,37.72)..(50.86,39.45)..controls(52.61,41.18)and(52.54,41.26)..(52.44,41.28)..controls(52.34,41.31)and(52.2,41.27)..(51.85,39.34)..controls(51.49,37.42)and(50.91,33.6)..(50.36,30.39)..controls(49.81,27.18)and(49.3,24.58)..(48.67,21.96)..controls(48.05,19.34)and(47.32,16.71)..(46.97,15.36)..controls(46.61,14.01)and(46.64,13.94)..(45.84,15.48)--cycle;
\path[fill=pwSeq] (84.28,38.96)..controls(87.01,37.38)and(90.93,34.24)..(91.66,31.86)..controls(92.39,29.48)and(89.93,27.86)..(87.09,28.5)..controls(84.25,29.13)and(81.04,32.02)..(79.54,34.42)..controls(78.04,36.81)and(78.26,38.71)..(79.13,39.64)..controls(80.01,40.57)and(81.54,40.54)..(84.28,38.96)--cycle;
\path[fill=pwSeq] (89.41,18.28)..controls(90.03,17.28)and(89.74,16.2)..(89.16,15.53)..controls(88.58,14.85)and(87.72,14.58)..(86.98,14.58)..controls(86.24,14.58)and(85.62,14.85)..(85.2,15.57)..controls(84.78,16.29)and(84.56,17.47)..(84.67,18.46)..controls(84.79,19.46)and(85.25,20.28)..(86.25,20.24)..controls(87.25,20.19)and(88.79,19.28)..(89.41,18.28)--cycle;
\path[fill=pwDoorTrivial] (93.96,25.16)..controls(90.63,25.43)and(89.24,23.31)..(90.34,20.45)..controls(91.44,17.6)and(95.02,14.02)..(97.13,12.22)..controls(99.24,10.41)and(99.87,10.38)..(100.99,10.92)..controls(102.1,11.46)and(103.71,12.58)..(104.94,14.11)..controls(106.17,15.65)and(107.02,17.61)..(104.81,19.92)..controls(102.59,22.23)and(97.3,24.89)..(93.96,25.16)--cycle;
\begin{scope}[cm={0.7236,0,0,1,(25.59,0)}]
\path[fill=pwPencilFill] (56.34,16.18)..controls(52.85,13.59)and(52.97,13.83)..(52.99,13.31)..controls(53,12.8)and(52.92,11.53)..(55.47,11.1)..controls(58.02,10.68)and(63.21,11.09)..(67.93,11.62)..controls(72.65,12.15)and(76.91,12.8)..(79.41,13.41)..controls(81.91,14.02)and(82.66,14.61)..(82.69,16.2)..controls(82.72,17.79)and(82.02,20.39)..(83.49,22.12)..controls(84.97,23.85)and(88.61,24.71)..(90.45,25.12)..controls(92.29,25.53)and(92.33,25.5)..(89.29,26.17)..controls(86.25,26.85)and(80.12,28.22)..(73.52,26.2)..controls(66.91,24.18)and(59.82,18.77)..(56.34,16.18)--cycle;
\end{scope}
\draw[ipeheavier] (24.65,25.1)..controls(28.65,9.1)and(88.65,9.1)..(92.65,25.1);
\draw[ipeheavier] (24.57,25.38)..controls(36.65,49.1)and(84.65,45.1)..(92.65,25.1);
\node[pwpole] at (24.87,25.28) {};
\node[pwpole] at (92.53,25.46) {};
\node[ipel] at (12.57,17.38) {$p_{1}$};
\node[ipel] at (95.69,29.53) {$p_{2}$};
\pwdisks{1.8}{74.46/39.33}
\node[ipel] at (25.02,9.74) {${\sf S}_1$};
\node[ipel] at (56.27,24.3) {${\sf F}$};
\node[ipel] at (83.72,38.76) {${\sf S}$};
\node[ipel] at (36.01,23.57) {${\sf L}$};
\pwdisks{1.8}{51.76/41.08}
\node[ipel] at (33.71,47.34) {${\sf S}_1$};
\pwdisks{1.8}{33.45/35.34,46.64/13.73}
\node[ipel] at (18.76,32.33) {${\sf D}^*$};
\pwdisks{1.8}{63.81/13.29}
\pwdisks{1.8}{82.38/16.59,90.39/20.86}
\node[ipel] at (76.5,17.1) {${\sf P}$};
\node[ipel] at (86.72,6.77) {${\sf S}$};
\node[ipel] at (94.17,14.91) {${\sf D}_0$};}
\pwdeffig{IB22ciii}{%
\useasboundingbox (0,0) rectangle (112.85,49.3);
\path[fill=pwDoor] (19.5,41.1)..controls(15.88,38.09)and(14.71,33.69)..(16.12,30.82)..controls(17.54,27.95)and(21.54,26.62)..(23.54,25.95)..controls(25.54,25.28)and(25.54,25.28)..(28.63,26.96)..controls(31.72,28.63)and(37.89,31.98)..(39.51,35.65)..controls(41.13,39.33)and(38.18,43.34)..(33.68,44.53)..controls(29.18,45.73)and(23.11,44.11)..(19.5,41.1)--cycle;
\path[fill=pwZone] (47.33,31.08)..controls(48.75,27.49)and(48.67,22.22)..(48.32,19)..controls(47.98,15.78)and(47.36,14.61)..(46.98,14.04)..controls(46.59,13.46)and(46.42,13.48)..(46.81,12.84)..controls(47.2,12.19)and(48.14,10.88)..(50.78,10.35)..controls(53.42,9.82)and(57.76,10.07)..(60.2,10.72)..controls(62.65,11.37)and(63.22,12.43)..(63.8,13.47)..controls(64.37,14.5)and(64.97,15.52)..(65.79,17.85)..controls(66.61,20.18)and(67.66,23.81)..(69.16,26.98)..controls(70.67,30.15)and(72.63,32.85)..(73.52,34.94)..controls(74.41,37.02)and(74.23,38.49)..(74.11,39.35)..controls(73.99,40.22)and(73.93,40.47)..(73.94,40.85)..controls(73.94,41.23)and(74.02,41.75)..(71.53,42.43)..controls(69.04,43.1)and(63.99,43.94)..(58.74,43.89)..controls(53.48,43.83)and(48.01,42.89)..(44.86,41.94)..controls(41.72,40.99)and(40.9,40.03)..(40.49,39.45)..controls(40.08,38.88)and(40.09,38.68)..(41.55,37.62)..controls(43.01,36.57)and(45.92,34.66)..(47.33,31.08)--cycle;
\path[fill=pwSeq] (35.02,21.77)..controls(36.78,21.05)and(37.48,20.6)..(39.19,19.75)..controls(40.91,18.9)and(43.64,17.65)..(45.11,15.9)..controls(46.57,14.15)and(46.76,11.89)..(43.15,11.84)..controls(39.53,11.78)and(32.1,13.91)..(28.88,16.39)..controls(25.66,18.86)and(26.65,21.67)..(28.55,22.58)..controls(30.45,23.49)and(33.27,22.5)..(35.02,21.77)--cycle;
\path[fill=pwCrossFill] (45.81,15.2)..controls(44.98,16.46)and(43.29,19.05)..(42.33,21.76)..controls(41.37,24.46)and(41.14,27.27)..(40.83,30.1)..controls(40.53,32.94)and(40.16,35.79)..(39.99,37.23)..controls(39.81,38.67)and(39.84,38.7)..(39.82,38.69)..controls(39.8,38.68)and(39.73,38.63)..(40.57,37.75)..controls(41.4,36.87)and(43.14,35.16)..(44.5,32.74)..controls(45.87,30.32)and(46.86,27.21)..(47.15,23.98)..controls(47.44,20.75)and(47.01,17.42)..(46.81,15.72)..controls(46.61,14.01)and(46.64,13.94)..(45.81,15.2)--cycle;
\path[fill=pwSeq] (84.28,38.96)..controls(87.01,37.38)and(90.93,34.24)..(91.66,31.86)..controls(92.39,29.48)and(89.93,27.86)..(87.09,28.5)..controls(84.25,29.13)and(81.04,32.02)..(79.54,34.42)..controls(78.04,36.81)and(78.26,38.71)..(79.13,39.64)..controls(80.01,40.57)and(81.54,40.54)..(84.28,38.96)--cycle;
\path[fill=pwSeq] (85.28,19.05)..controls(85.99,19.26)and(86.96,18.74)..(87.82,17.37)..controls(88.69,15.99)and(89.45,13.75)..(89.04,12.6)..controls(88.64,11.46)and(87.08,11.4)..(85.99,12.31)..controls(84.91,13.23)and(84.3,15.11)..(84.22,16.52)..controls(84.14,17.92)and(84.58,18.85)..(85.28,19.05)--cycle;
\path[fill=pwDoorTrivial] (93.96,24.85)..controls(90.3,24.87)and(88.27,22.25)..(89.37,19.39)..controls(90.46,16.54)and(94.7,13.46)..(97.13,11.9)..controls(99.56,10.34)and(100.19,10.31)..(101.31,10.85)..controls(102.43,11.39)and(104.03,12.51)..(105.26,14.04)..controls(106.49,15.58)and(107.35,17.54)..(105.13,19.85)..controls(102.91,22.16)and(97.62,24.82)..(93.96,24.85)--cycle;
\path[fill=pwSeq] (70.51,16.9)..controls(71.86,17.01)and(72.48,17.04)..(73.05,16.08)..controls(73.62,15.12)and(74.13,13.18)..(72.83,12.03)..controls(71.53,10.88)and(68.41,10.53)..(66.81,11.39)..controls(65.21,12.25)and(65.12,14.32)..(66.11,15.46)..controls(67.1,16.59)and(69.17,16.79)..(70.51,16.9)--cycle;
\path[fill=pwLock] (76.16,15.15)..controls(80.48,8.84)and(79.04,6.47)..(77.53,5.8)..controls(76.02,5.12)and(74.44,6.12)..(73.9,7.45)..controls(73.37,8.78)and(73.88,10.43)..(75.88,14.77);
\path[fill=pwPencilFill] (74.62,22.15)..controls(74.39,19.84)and(74.95,17.25)..(75.45,15.64)..controls(75.94,14.04)and(76.37,13.42)..(77.64,13.32)..controls(78.92,13.23)and(81.04,13.65)..(81.86,14.89)..controls(82.67,16.12)and(82.18,18.17)..(82.31,19.51)..controls(82.44,20.85)and(83.2,21.48)..(85.16,22.31)..controls(87.12,23.13)and(90.28,24.15)..(91.73,24.76)..controls(93.18,25.37)and(92.92,25.57)..(90.16,26.11)..controls(87.4,26.66)and(82.16,27.56)..(79.02,27)..controls(75.88,26.45)and(74.85,24.45)..(74.62,22.15)--cycle;
\draw[ipeheavier] (24.65,25.1)..controls(28.65,9.1)and(88.65,9.1)..(92.65,25.1);
\draw[ipeheavier] (24.57,25.38)..controls(36.65,49.1)and(84.65,45.1)..(92.65,25.1);
\node[pwpole] at (24.87,25.28) {};
\node[pwpole] at (92.53,25.46) {};
\node[ipel] at (12.57,17.38) {$p_{1}$};
\node[ipel] at (95.69,29.53) {$p_{2}$};
\pwdisks{1.8}{74.46/39.33}
\node[ipel] at (25.02,9.74) {${\sf S}_1$};
\node[ipel] at (56.27,24.3) {${\sf F}$};
\node[ipel] at (83.72,38.76) {${\sf S}$};
\pwdisks{1.8}{46.64/13.73,63.81/13.29}
\pwdisks{1.8}{39.98/38.47}
\node[ipel] at (34.97,23.08) {${\sf L}$};
\node[ipel] at (21.57,34.35) {${\sf D}^*$};
\pwdisks{1.8}{76.08/14.81,81.91/16.38,89.09/19.7}
\node[ipel] at (66.5,3.4) {${\sf S}$};
\node[ipel] at (80.19,4.47) {${\sf H}$};
\node[ipel] at (76.61,18.02) {${\sf P}$};
\node[ipel] at (89.51,5.6) {${\sf S}$};
\node[ipel] at (95.14,14.88) {${\sf D}_0$};}
\pwdeffig{IB22civ}{%
\useasboundingbox (0,0) rectangle (112.85,49.3);
\path[fill=pwDoor] (19.5,41.1)..controls(15.88,38.09)and(14.71,33.69)..(16.12,30.82)..controls(17.54,27.95)and(21.54,26.62)..(23.54,25.95)..controls(25.54,25.28)and(25.54,25.28)..(28.63,26.96)..controls(31.72,28.63)and(37.89,31.98)..(39.51,35.65)..controls(41.13,39.33)and(38.18,43.34)..(33.68,44.53)..controls(29.18,45.73)and(23.11,44.11)..(19.5,41.1)--cycle;
\path[fill=pwZone] (47.33,31.08)..controls(48.75,27.49)and(48.67,22.22)..(48.32,19)..controls(47.98,15.78)and(47.36,14.61)..(46.98,14.04)..controls(46.59,13.46)and(46.42,13.48)..(46.81,12.84)..controls(47.2,12.19)and(48.14,10.88)..(50.78,10.35)..controls(53.42,9.82)and(57.76,10.07)..(60.2,10.72)..controls(62.65,11.37)and(63.22,12.43)..(63.8,13.47)..controls(64.37,14.5)and(64.97,15.52)..(65.79,17.85)..controls(66.61,20.18)and(67.66,23.81)..(69.16,26.98)..controls(70.67,30.15)and(72.63,32.85)..(73.52,34.94)..controls(74.41,37.02)and(74.23,38.49)..(74.11,39.35)..controls(73.99,40.22)and(73.93,40.47)..(73.94,40.85)..controls(73.94,41.23)and(74.02,41.75)..(71.53,42.43)..controls(69.04,43.1)and(63.99,43.94)..(58.74,43.89)..controls(53.48,43.83)and(48.01,42.89)..(44.86,41.94)..controls(41.72,40.99)and(40.9,40.03)..(40.49,39.45)..controls(40.08,38.88)and(40.09,38.68)..(41.55,37.62)..controls(43.01,36.57)and(45.92,34.66)..(47.33,31.08)--cycle;
\path[fill=pwSeq] (35.02,21.77)..controls(36.78,21.05)and(37.48,20.6)..(39.19,19.75)..controls(40.91,18.9)and(43.64,17.65)..(45.11,15.9)..controls(46.57,14.15)and(46.76,11.89)..(43.15,11.84)..controls(39.53,11.78)and(32.1,13.91)..(28.88,16.39)..controls(25.66,18.86)and(26.65,21.67)..(28.55,22.58)..controls(30.45,23.49)and(33.27,22.5)..(35.02,21.77)--cycle;
\path[fill=pwCrossFill] (45.81,15.2)..controls(44.98,16.46)and(43.29,19.05)..(42.33,21.76)..controls(41.37,24.46)and(41.14,27.27)..(40.83,30.1)..controls(40.53,32.94)and(40.16,35.79)..(39.99,37.23)..controls(39.81,38.67)and(39.84,38.7)..(39.82,38.69)..controls(39.8,38.68)and(39.73,38.63)..(40.57,37.75)..controls(41.4,36.87)and(43.14,35.16)..(44.5,32.74)..controls(45.87,30.32)and(46.86,27.21)..(47.15,23.98)..controls(47.44,20.75)and(47.01,17.42)..(46.81,15.72)..controls(46.61,14.01)and(46.64,13.94)..(45.81,15.2)--cycle;
\path[fill=pwSeq] (84.28,38.96)..controls(87.01,37.38)and(90.93,34.24)..(91.66,31.86)..controls(92.39,29.48)and(89.93,27.86)..(87.09,28.5)..controls(84.25,29.13)and(81.04,32.02)..(79.54,34.42)..controls(78.04,36.81)and(78.26,38.71)..(79.13,39.64)..controls(80.01,40.57)and(81.54,40.54)..(84.28,38.96)--cycle;
\path[fill=pwSeq] (89.41,18.28)..controls(90.03,17.28)and(89.74,16.2)..(89.16,15.53)..controls(88.58,14.85)and(87.72,14.58)..(86.98,14.58)..controls(86.24,14.58)and(85.62,14.85)..(85.2,15.57)..controls(84.78,16.29)and(84.56,17.47)..(84.67,18.46)..controls(84.79,19.46)and(85.25,20.28)..(86.25,20.24)..controls(87.25,20.19)and(88.79,19.28)..(89.41,18.28)--cycle;
\path[fill=pwDoorTrivial] (93.96,25.16)..controls(90.63,25.43)and(89.24,23.31)..(90.34,20.45)..controls(91.44,17.6)and(95.02,14.02)..(97.13,12.22)..controls(99.24,10.41)and(99.87,10.38)..(100.99,10.92)..controls(102.1,11.46)and(103.71,12.58)..(104.94,14.11)..controls(106.17,15.65)and(107.02,17.61)..(104.81,19.92)..controls(102.59,22.23)and(97.3,24.89)..(93.96,25.16)--cycle;
\begin{scope}[cm={0.7236,0,0,1,(25.59,0)}]
\path[fill=pwPencilFill] (56.34,16.18)..controls(52.85,13.59)and(52.97,13.83)..(52.99,13.31)..controls(53,12.8)and(52.92,11.53)..(55.47,11.1)..controls(58.02,10.68)and(63.21,11.09)..(67.93,11.62)..controls(72.65,12.15)and(76.91,12.8)..(79.41,13.41)..controls(81.91,14.02)and(82.66,14.61)..(82.69,16.2)..controls(82.72,17.79)and(82.02,20.39)..(83.49,22.12)..controls(84.97,23.85)and(88.61,24.71)..(90.45,25.12)..controls(92.29,25.53)and(92.33,25.5)..(89.29,26.17)..controls(86.25,26.85)and(80.12,28.22)..(73.52,26.2)..controls(66.91,24.18)and(59.82,18.77)..(56.34,16.18)--cycle;
\end{scope}
\draw[ipeheavier] (24.65,25.1)..controls(28.65,9.1)and(88.65,9.1)..(92.65,25.1);
\draw[ipeheavier] (24.57,25.38)..controls(36.65,49.1)and(84.65,45.1)..(92.65,25.1);
\node[pwpole] at (24.87,25.28) {};
\node[pwpole] at (92.53,25.46) {};
\node[ipel] at (12.57,17.38) {$p_{1}$};
\node[ipel] at (95.69,29.53) {$p_{2}$};
\pwdisks{1.8}{74.46/39.33}
\node[ipel] at (25.02,9.74) {${\sf S}_1$};
\node[ipel] at (56.27,24.3) {${\sf F}$};
\node[ipel] at (83.72,38.76) {${\sf S}$};
\pwdisks{1.8}{46.64/13.73,63.81/13.29}
\pwdisks{1.8}{39.98/38.47}
\node[ipel] at (34.97,23.08) {${\sf L}$};
\node[ipel] at (21.57,34.35) {${\sf D}^*$};
\pwdisks{1.8}{82.38/16.59,90.39/20.86}
\node[ipel] at (76.5,17.1) {${\sf P}$};
\node[ipel] at (86.72,6.77) {${\sf S}$};
\node[ipel] at (94.17,14.91) {${\sf D}_0$};}
\pwdeffig{IB23ai}{%
\useasboundingbox (0,0) rectangle (160.4,52.4);
\path[fill=pwDoorAny] (119.94,33.76)..controls(116.97,31.39)and(114.82,28.36)..(114.93,25.95)..controls(115.04,23.55)and(117.41,21.77)..(118.6,20.88)..controls(119.79,19.99)and(119.79,19.99)..(123.29,21.22)..controls(126.8,22.45)and(133.8,24.91)..(135.58,28.16)..controls(137.36,31.42)and(133.92,35.47)..(130.3,36.65)..controls(126.69,37.83)and(122.91,36.13)..(119.94,33.76)--cycle;
\path[fill=pwSeq] (111.25,35.45)..controls(112.56,35.18)and(114.18,33.8)..(114.04,32.08)..controls(113.9,30.37)and(111.98,28.33)..(110.33,28.2)..controls(108.67,28.07)and(107.28,29.86)..(106.93,31.15)..controls(106.58,32.44)and(107.27,33.24)..(108.11,34.06)..controls(108.96,34.88)and(109.95,35.73)..(111.25,35.45)--cycle;
\path[fill=pwLock] (95.70,37.75)..controls(92.60,43.51)and(94.48,46.20)..(96.04,46.92)..controls(97.59,47.63)and(98.84,46.35)..(99.10,45.02)..controls(99.36,43.69)and(98.64,42.31)..(95.96,38.14);
\path[fill=pwSeq] (94.91,12.28)..controls(98.39,12.69)and(101.76,13.84)..(105.13,15.11)..controls(108.5,16.38)and(111.88,17.77)..(114.72,17.35)..controls(117.56,16.92)and(119.86,14.69)..(114.11,12.01)..controls(108.37,9.33)and(94.58,6.22)..(88.26,6.24)..controls(81.94,6.26)and(83.09,9.41)..(85.46,10.82)..controls(87.83,12.23)and(91.43,11.88)..(94.91,12.28)--cycle;
\path[fill=pwSeq] (87.88,42.4)..controls(89.3,42.26)and(90.86,41.84)..(91.7,40.35)..controls(92.53,38.86)and(92.63,36.3)..(91.24,34.93)..controls(89.85,33.55)and(86.98,33.36)..(85.51,34.78)..controls(84.04,36.2)and(83.98,39.22)..(84.58,40.81)..controls(85.19,42.39)and(86.46,42.54)..(87.88,42.4)--cycle;
\path[fill=pwLock] (58.37,37.18)..controls(53.83,43.35)and(55.18,45.76)..(56.67,46.49)..controls(58.15,47.22)and(59.77,46.27)..(60.35,44.96)..controls(60.93,43.65)and(60.48,41.98)..(58.63,37.58);
\path[fill=pwSeq] (65.77,40.49)..controls(66.77,40.29)and(67.21,39.22)..(67.61,38.11)..controls(68.01,37)and(68.37,35.86)..(67.57,34.96)..controls(66.77,34.06)and(64.82,33.41)..(63.8,33.75)..controls(62.79,34.1)and(62.71,35.46)..(62.52,36.56)..controls(62.32,37.65)and(62,38.49)..(62.61,39.25)..controls(63.22,40.01)and(64.77,40.69)..(65.77,40.49)--cycle;
\path[fill=pwSeq] (42.25,35.06)..controls(43.32,35.48)and(44.36,35.74)..(45.7,35.1)..controls(47.03,34.47)and(48.66,32.93)..(48.13,31.14)..controls(47.6,29.35)and(44.91,27.29)..(43.03,27.64)..controls(41.15,27.99)and(40.09,30.74)..(40.1,32.4)..controls(40.1,34.07)and(41.19,34.64)..(42.25,35.06)--cycle;
\path[fill=pwDoorAny] (25.03,35.77)..controls(22.47,32.99)and(21.3,28.58)..(22.72,25.71)..controls(24.13,22.84)and(28.13,21.51)..(30.13,20.84)..controls(32.13,20.18)and(32.13,20.18)..(33.58,21.05)..controls(35.03,21.91)and(37.92,23.65)..(38.48,27.1)..controls(39.03,30.55)and(37.25,35.71)..(34.39,37.71)..controls(31.53,39.71)and(27.59,38.55)..(25.03,35.77)--cycle;
\path[fill=pwCrossFill] (66.72,10.21)..controls(65.39,11.83)and(62.85,15.12)..(62.03,18.06)..controls(61.21,21.01)and(62.11,23.61)..(63.53,26.87)..controls(64.96,30.13)and(66.9,34.04)..(67.89,35.96)..controls(68.88,37.88)and(68.91,37.8)..(68.65,36.16)..controls(68.39,34.53)and(67.84,31.33)..(67.48,28.86)..controls(67.12,26.4)and(66.94,24.67)..(66.84,22.83)..controls(66.73,20.99)and(66.7,19.04)..(66.96,16.66)..controls(67.21,14.27)and(67.75,11.45)..(67.96,10.03)..controls(68.17,8.61)and(68.05,8.58)..(66.72,10.21)--cycle;
\path[fill=pwZone] (67.99,21.21)..controls(67.92,17.49)and(68.19,13.59)..(68.17,11.62)..controls(68.16,9.66)and(67.87,9.64)..(68,9.08)..controls(68.12,8.52)and(68.66,7.43)..(70.45,6.96)..controls(72.24,6.48)and(75.27,6.62)..(77.43,6.47)..controls(79.59,6.32)and(80.87,5.88)..(81.64,8.74)..controls(82.42,11.59)and(82.69,17.75)..(82.54,23.52)..controls(82.38,29.29)and(81.8,34.67)..(81.14,37.29)..controls(80.49,39.92)and(79.76,39.8)..(78.06,39.71)..controls(76.36,39.63)and(73.69,39.59)..(71.87,39.42)..controls(70.05,39.26)and(69.08,38.98)..(68.66,38.41)..controls(68.24,37.84)and(68.37,36.99)..(68.5,35.87)..controls(68.62,34.75)and(68.75,33.37)..(68.61,30.91)..controls(68.47,28.46)and(68.06,24.92)..(67.99,21.21)--cycle;
\path[fill=pwPencilFill] (95.3,28.42)..controls(94.37,31.9)and(94.81,35.26)..(95.06,36.88)..controls(95.31,38.51)and(95.37,38.4)..(97.1,38.12)..controls(98.83,37.84)and(102.24,37.39)..(103.74,35.89)..controls(105.24,34.4)and(104.84,31.87)..(106.26,29.41)..controls(107.68,26.94)and(110.93,24.55)..(113.77,23.12)..controls(116.62,21.69)and(119.07,21.23)..(120.16,21.1)..controls(121.25,20.97)and(120.99,21.16)..(117.53,20.66)..controls(114.08,20.15)and(107.43,18.93)..(102.97,20.13)..controls(98.5,21.33)and(96.22,24.93)..(95.3,28.42)--cycle;
\path[fill=pwSeq] (44.25,16.01)..controls(47.79,14.74)and(52.03,13.21)..(55.96,12.39)..controls(59.89,11.57)and(63.5,11.45)..(65.92,9.86)..controls(68.34,8.27)and(69.57,5.21)..(63.74,5.12)..controls(57.91,5.03)and(45.02,7.93)..(39.07,10.78)..controls(33.12,13.63)and(34.11,16.44)..(36.01,17.35)..controls(37.91,18.26)and(40.72,17.27)..(44.25,16.01)--cycle;
\path[fill=pwPencilFill] (45.21,23.44)..controls(48.22,24.56)and(49.55,25.81)..(49.87,27.91)..controls(50.19,30)and(49.51,32.94)..(50.47,34.75)..controls(51.43,36.55)and(54.02,37.22)..(55.86,37.48)..controls(57.7,37.74)and(58.79,37.58)..(59.61,34.48)..controls(60.44,31.38)and(61.01,25.33)..(56.49,22.5)..controls(51.96,19.67)and(42.35,20.05)..(37.56,20.23)..controls(32.76,20.41)and(32.78,20.38)..(35.14,20.86)..controls(37.5,21.34)and(42.19,22.32)..(45.21,23.44)--cycle;
\draw[ipeheavier] (32.22,20.13)..controls(36.22,4.13)and(112.43,4.27)..(119.97,20.27);
\draw[ipeheavier] (32.14,20.41)..controls(44.22,44.13)and(112.28,44.09)..(120.07,20.33);
\node[pwpole] at (32.45,20.30) {};
\node[ipel] at (35.3,3.8) {${\sf S}_{1}$};
\node[ipel] at (124.07,17.17) {$p_{2}$};
\node[pwpole] at (119.83,20.37) {};
\pwdisks{1.8}{68.59/37.84,68.59/8.13,80.54/8.32}
\node[ipel] at (70.45,21.13) {${\sf F}$};
\pwdisks{1.8}{59.25/36.23}
\node[ipel] at (56.2,14.31) {${\sf L}$};
\pwdisks{1.8}{50.65/34.05}
\node[ipel] at (26.17,27.71) {${\sf D}$};
\pwdisks{1.8}{38.75/27.99}
\node[ipel] at (38.1,36.91) {${\sf S}$};
\node[ipel] at (61.79,43.09) {${\sf S}_1$};
\node[ipel] at (48.08,41.03) {${\sf H}$};
\node[ipel] at (98.33,23.43) {${\sf P}$};
\pwdisks{1.8}{104.41/33.92,95.12/36.99,81.14/38.64}
\node[ipel] at (107.86,3.94) {${\sf S}$};
\node[ipel] at (84.98,43.14) {${\sf S}$};
\node[ipel] at (100.6,41.4) {${\sf H}$};
\node[ipel] at (111.25,36.21) {${\sf S}$};
\node[ipel] at (123.2,26.85) {${\sf D}$};
\pwdisks{1.8}{115.32/27.85}
\node[ipel] at (20.33,15.5) {$p_{1}$};
\node[ipel] at (51.61,24.23) {${\sf P}$};}
\pwdeffig{IB23aii}{%
\useasboundingbox (0,0) rectangle (160.4,52.4);
\path[fill=pwLock] (68.51,38.42)..controls(64.72,44.1)and(65.29,46.25)..(66.29,47.08)..controls(67.3,47.9)and(68.75,47.39)..(69.54,46.06)..controls(70.32,44.74)and(70.44,42.59)..(68.77,38.82);
\path[fill=pwDoorAny] (119.94,33.76)..controls(116.97,31.39)and(114.82,28.36)..(114.93,25.95)..controls(115.04,23.55)and(117.41,21.77)..(118.6,20.88)..controls(119.79,19.99)and(119.79,19.99)..(123.29,21.22)..controls(126.8,22.45)and(133.8,24.91)..(135.58,28.16)..controls(137.36,31.42)and(133.92,35.47)..(130.3,36.65)..controls(126.69,37.83)and(122.91,36.13)..(119.94,33.76)--cycle;
\path[fill=pwSeq] (111.25,35.45)..controls(112.56,35.18)and(114.18,33.8)..(114.04,32.08)..controls(113.9,30.37)and(111.98,28.33)..(110.33,28.2)..controls(108.67,28.07)and(107.28,29.86)..(106.93,31.15)..controls(106.58,32.44)and(107.27,33.24)..(108.11,34.06)..controls(108.96,34.88)and(109.95,35.73)..(111.25,35.45)--cycle;
\path[fill=pwLock] (95.70,37.75)..controls(92.60,43.51)and(94.48,46.20)..(96.04,46.92)..controls(97.59,47.63)and(98.84,46.35)..(99.10,45.02)..controls(99.36,43.69)and(98.64,42.31)..(95.96,38.14);
\path[fill=pwSeq] (94.91,12.28)..controls(98.39,12.69)and(101.76,13.84)..(105.13,15.11)..controls(108.5,16.38)and(111.88,17.77)..(114.72,17.35)..controls(117.56,16.92)and(119.86,14.69)..(114.11,12.01)..controls(108.37,9.33)and(94.58,6.22)..(88.26,6.24)..controls(81.94,6.26)and(83.09,9.41)..(85.46,10.82)..controls(87.83,12.23)and(91.43,11.88)..(94.91,12.28)--cycle;
\path[fill=pwSeq] (87.88,42.4)..controls(89.3,42.26)and(90.86,41.84)..(91.7,40.35)..controls(92.53,38.86)and(92.63,36.3)..(91.24,34.93)..controls(89.85,33.55)and(86.98,33.36)..(85.51,34.78)..controls(84.04,36.2)and(83.98,39.22)..(84.58,40.81)..controls(85.19,42.39)and(86.46,42.54)..(87.88,42.4)--cycle;
\path[fill=pwSeq] (42.57,35.29)..controls(43.95,35.94)and(45.63,36.67)..(47.51,36.14)..controls(49.4,35.61)and(51.5,33.81)..(50.65,31.79)..controls(49.8,29.76)and(46.01,27.5)..(43.58,27.74)..controls(41.15,27.99)and(40.09,30.74)..(40.1,32.4)..controls(40.1,34.07)and(41.19,34.64)..(42.57,35.29)--cycle;
\path[fill=pwDoorAny] (25.03,35.77)..controls(22.47,32.99)and(21.3,28.58)..(22.72,25.71)..controls(24.13,22.84)and(28.13,21.51)..(30.13,20.84)..controls(32.13,20.18)and(32.13,20.18)..(33.58,21.05)..controls(35.03,21.91)and(37.92,23.65)..(38.48,27.1)..controls(39.03,30.55)and(37.25,35.71)..(34.39,37.71)..controls(31.53,39.71)and(27.59,38.55)..(25.03,35.77)--cycle;
\path[fill=pwCrossFill] (66.72,10.21)..controls(65.39,11.83)and(62.85,15.12)..(62.03,18.06)..controls(61.21,21.01)and(62.11,23.61)..(63.53,26.87)..controls(64.96,30.13)and(66.9,34.04)..(67.89,35.96)..controls(68.88,37.88)and(68.91,37.8)..(68.65,36.16)..controls(68.39,34.53)and(67.84,31.33)..(67.48,28.86)..controls(67.12,26.4)and(66.94,24.67)..(66.84,22.83)..controls(66.73,20.99)and(66.7,19.04)..(66.96,16.66)..controls(67.21,14.27)and(67.75,11.45)..(67.96,10.03)..controls(68.17,8.61)and(68.05,8.58)..(66.72,10.21)--cycle;
\path[fill=pwZone] (67.99,21.21)..controls(67.92,17.49)and(68.19,13.59)..(68.17,11.62)..controls(68.16,9.66)and(67.87,9.64)..(68,9.08)..controls(68.12,8.52)and(68.66,7.43)..(70.45,6.96)..controls(72.24,6.48)and(75.27,6.62)..(77.43,6.47)..controls(79.59,6.32)and(80.87,5.88)..(81.64,8.74)..controls(82.42,11.59)and(82.69,17.75)..(82.54,23.52)..controls(82.38,29.29)and(81.8,34.67)..(81.14,37.29)..controls(80.49,39.92)and(79.76,39.8)..(78.06,39.71)..controls(76.36,39.63)and(73.69,39.59)..(71.87,39.42)..controls(70.05,39.26)and(69.08,38.98)..(68.66,38.41)..controls(68.24,37.84)and(68.37,36.99)..(68.5,35.87)..controls(68.62,34.75)and(68.75,33.37)..(68.61,30.91)..controls(68.47,28.46)and(68.06,24.92)..(67.99,21.21)--cycle;
\path[fill=pwPencilFill] (95.3,28.42)..controls(94.37,31.9)and(94.81,35.26)..(95.06,36.88)..controls(95.31,38.51)and(95.37,38.4)..(97.1,38.12)..controls(98.83,37.84)and(102.24,37.39)..(103.74,35.89)..controls(105.24,34.4)and(104.84,31.87)..(106.26,29.41)..controls(107.68,26.94)and(110.93,24.55)..(113.77,23.12)..controls(116.62,21.69)and(119.07,21.23)..(120.16,21.1)..controls(121.25,20.97)and(120.99,21.16)..(117.53,20.66)..controls(114.08,20.15)and(107.43,18.93)..(102.97,20.13)..controls(98.5,21.33)and(96.22,24.93)..(95.3,28.42)--cycle;
\path[fill=pwSeq] (44.25,16.01)..controls(47.79,14.74)and(52.03,13.21)..(55.96,12.39)..controls(59.89,11.57)and(63.5,11.45)..(65.92,9.86)..controls(68.34,8.27)and(69.57,5.21)..(63.74,5.12)..controls(57.91,5.03)and(45.02,7.93)..(39.07,10.78)..controls(33.12,13.63)and(34.11,16.44)..(36.01,17.35)..controls(37.91,18.26)and(40.72,17.27)..(44.25,16.01)--cycle;
\path[fill=pwPencilFill] (46.28,25.66)..controls(49.56,27.31)and(51,28.79)..(51.74,30.92)..controls(52.48,33.04)and(52.51,35.81)..(55.18,37.24)..controls(57.85,38.67)and(63.16,38.75)..(65.84,38.9)..controls(68.52,39.05)and(68.57,39.27)..(67.34,36.37)..controls(66.11,33.46)and(63.6,27.43)..(57.62,24.25)..controls(51.64,21.07)and(42.19,20.75)..(37.48,20.58)..controls(32.76,20.41)and(32.78,20.38)..(35.34,21.29)..controls(37.9,22.19)and(43.01,24.01)..(46.28,25.66)--cycle;
\draw[ipeheavier] (32.22,20.13)..controls(36.22,4.13)and(112.43,4.27)..(119.97,20.27);
\draw[ipeheavier] (32.14,20.41)..controls(44.22,44.13)and(112.28,44.09)..(120.07,20.33);
\node[pwpole] at (32.45,20.30) {};
\node[ipel] at (35.3,3.8) {${\sf S}_{1}$};
\node[ipel] at (124.07,17.17) {$p_{2}$};
\node[pwpole] at (119.83,20.37) {};
\pwdisks{1.8}{68.59/37.84,68.59/8.13,80.54/8.32}
\node[ipel] at (70.45,21.13) {${\sf F}$};
\node[ipel] at (56.2,14.31) {${\sf L}$};
\node[ipel] at (26.17,27.71) {${\sf D}$};
\pwdisks{1.8}{38.75/27.99}
\node[ipel] at (38.1,36.91) {${\sf S}$};
\node[ipel] at (98.33,23.43) {${\sf P}$};
\pwdisks{1.8}{104.41/33.92,95.12/36.99,81.14/38.64}
\node[ipel] at (107.86,3.94) {${\sf S}$};
\node[ipel] at (84.98,43.14) {${\sf S}$};
\node[ipel] at (100.6,41.4) {${\sf H}$};
\node[ipel] at (111.25,36.21) {${\sf S}$};
\node[ipel] at (123.2,26.85) {${\sf D}$};
\pwdisks{1.8}{115.32/27.85,52.97/34.85}
\node[ipel] at (57.88,40.53) {${\sf H}$};
\node[ipel] at (18.84,15.78) {$p_{1}$};
\node[ipel] at (54.05,26.52) {${\sf P}$};}
\pwdeffig{IB23aiii}{%
\useasboundingbox (0,0) rectangle (160.4,52.4);
\path[fill=pwPencilFill] (82.59,36)..controls(81.77,39.33)and(82.67,39.82)..(85.1,39.73)..controls(87.52,39.63)and(91.48,38.96)..(95.15,38.4)..controls(98.83,37.84)and(102.24,37.39)..(103.74,35.89)..controls(105.24,34.4)and(104.84,31.87)..(106.26,29.41)..controls(107.68,26.94)and(110.93,24.55)..(113.77,23.12)..controls(116.62,21.69)and(119.07,21.23)..(120.16,21.1)..controls(121.25,20.97)and(120.99,21.16)..(115.48,21.09)..controls(109.98,21.01)and(99.23,20.65)..(92.59,23.57)..controls(85.95,26.48)and(83.41,32.66)..(82.59,36)--cycle;
\path[fill=pwLock] (68.51,38.42)..controls(64.72,44.1)and(65.29,46.25)..(66.29,47.08)..controls(67.3,47.9)and(68.75,47.39)..(69.54,46.06)..controls(70.32,44.74)and(70.44,42.59)..(68.77,38.82);
\path[fill=pwDoorAny] (119.94,33.76)..controls(116.97,31.39)and(114.82,28.36)..(114.93,25.95)..controls(115.04,23.55)and(117.41,21.77)..(118.6,20.88)..controls(119.79,19.99)and(119.79,19.99)..(123.29,21.22)..controls(126.8,22.45)and(133.8,24.91)..(135.58,28.16)..controls(137.36,31.42)and(133.92,35.47)..(130.3,36.65)..controls(126.69,37.83)and(122.91,36.13)..(119.94,33.76)--cycle;
\path[fill=pwSeq] (111.25,35.45)..controls(112.56,35.18)and(114.18,33.8)..(114.04,32.08)..controls(113.9,30.37)and(111.98,28.33)..(110.33,28.2)..controls(108.67,28.07)and(107.28,29.86)..(106.93,31.15)..controls(106.58,32.44)and(107.27,33.24)..(108.11,34.06)..controls(108.96,34.88)and(109.95,35.73)..(111.25,35.45)--cycle;
\path[fill=pwSeq] (94.91,12.28)..controls(98.39,12.69)and(101.76,13.84)..(105.13,15.11)..controls(108.5,16.38)and(111.88,17.77)..(114.72,17.35)..controls(117.56,16.92)and(119.86,14.69)..(114.11,12.01)..controls(108.37,9.33)and(94.58,6.22)..(88.26,6.24)..controls(81.94,6.26)and(83.09,9.41)..(85.46,10.82)..controls(87.83,12.23)and(91.43,11.88)..(94.91,12.28)--cycle;
\path[fill=pwSeq] (42.57,35.29)..controls(43.95,35.94)and(45.63,36.67)..(47.51,36.14)..controls(49.4,35.61)and(51.5,33.81)..(50.65,31.79)..controls(49.8,29.76)and(46.01,27.5)..(43.58,27.74)..controls(41.15,27.99)and(40.09,30.74)..(40.1,32.4)..controls(40.1,34.07)and(41.19,34.64)..(42.57,35.29)--cycle;
\path[fill=pwDoorAny] (25.03,35.77)..controls(22.47,32.99)and(21.3,28.58)..(22.72,25.71)..controls(24.13,22.84)and(28.13,21.51)..(30.13,20.84)..controls(32.13,20.18)and(32.13,20.18)..(33.58,21.05)..controls(35.03,21.91)and(37.92,23.65)..(38.48,27.1)..controls(39.03,30.55)and(37.25,35.71)..(34.39,37.71)..controls(31.53,39.71)and(27.59,38.55)..(25.03,35.77)--cycle;
\path[fill=pwCrossFill] (66.72,10.21)..controls(65.39,11.83)and(62.85,15.12)..(62.03,18.06)..controls(61.21,21.01)and(62.11,23.61)..(63.53,26.87)..controls(64.96,30.13)and(66.9,34.04)..(67.89,35.96)..controls(68.88,37.88)and(68.91,37.8)..(68.65,36.16)..controls(68.39,34.53)and(67.84,31.33)..(67.48,28.86)..controls(67.12,26.4)and(66.94,24.67)..(66.84,22.83)..controls(66.73,20.99)and(66.7,19.04)..(66.96,16.66)..controls(67.21,14.27)and(67.75,11.45)..(67.96,10.03)..controls(68.17,8.61)and(68.05,8.58)..(66.72,10.21)--cycle;
\path[fill=pwZone] (67.99,21.21)..controls(67.92,17.49)and(68.19,13.59)..(68.17,11.62)..controls(68.16,9.66)and(67.87,9.64)..(68,9.08)..controls(68.12,8.52)and(68.66,7.43)..(70.45,6.96)..controls(72.24,6.48)and(75.27,6.62)..(77.43,6.47)..controls(79.59,6.32)and(80.87,5.88)..(81.64,8.74)..controls(82.42,11.59)and(82.69,17.75)..(82.54,23.52)..controls(82.38,29.29)and(81.8,34.67)..(81.14,37.29)..controls(80.49,39.92)and(79.76,39.8)..(78.06,39.71)..controls(76.36,39.63)and(73.69,39.59)..(71.87,39.42)..controls(70.05,39.26)and(69.08,38.98)..(68.66,38.41)..controls(68.24,37.84)and(68.37,36.99)..(68.5,35.87)..controls(68.62,34.75)and(68.75,33.37)..(68.61,30.91)..controls(68.47,28.46)and(68.06,24.92)..(67.99,21.21)--cycle;
\path[fill=pwSeq] (44.25,16.01)..controls(47.79,14.74)and(52.03,13.21)..(55.96,12.39)..controls(59.89,11.57)and(63.5,11.45)..(65.92,9.86)..controls(68.34,8.27)and(69.57,5.21)..(63.74,5.12)..controls(57.91,5.03)and(45.02,7.93)..(39.07,10.78)..controls(33.12,13.63)and(34.11,16.44)..(36.01,17.35)..controls(37.91,18.26)and(40.72,17.27)..(44.25,16.01)--cycle;
\path[fill=pwPencilFill] (46.28,25.66)..controls(49.56,27.31)and(51,28.79)..(51.74,30.92)..controls(52.48,33.04)and(52.51,35.81)..(55.18,37.24)..controls(57.85,38.67)and(63.16,38.75)..(65.84,38.9)..controls(68.52,39.05)and(68.57,39.27)..(67.34,36.37)..controls(66.11,33.46)and(63.6,27.43)..(57.62,24.25)..controls(51.64,21.07)and(42.19,20.75)..(37.48,20.58)..controls(32.76,20.41)and(32.78,20.38)..(35.34,21.29)..controls(37.9,22.19)and(43.01,24.01)..(46.28,25.66)--cycle;
\draw[ipeheavier] (32.22,20.13)..controls(36.22,4.13)and(112.43,4.27)..(119.97,20.27);
\draw[ipeheavier] (32.14,20.41)..controls(44.22,44.13)and(112.28,44.09)..(120.07,20.33);
\node[pwpole] at (32.45,20.30) {};
\node[ipel] at (35.3,3.8) {${\sf S}_{1}$};
\node[ipel] at (124.07,17.17) {$p_{2}$};
\node[pwpole] at (119.83,20.37) {};
\pwdisks{1.8}{68.59/37.84,68.59/8.13,80.54/8.32}
\node[ipel] at (70.45,21.13) {${\sf F}_1$};
\node[ipel] at (56.2,14.31) {${\sf L}$};
\node[ipel] at (26.17,27.71) {${\sf D}$};
\pwdisks{1.8}{38.75/27.99}
\node[ipel] at (38.1,36.91) {${\sf S}$};
\pwdisks{1.8}{104.41/33.92,81.14/38.64}
\node[ipel] at (107.86,3.94) {${\sf S}$};
\node[ipel] at (111.25,36.21) {${\sf S}$};
\node[ipel] at (123.2,26.85) {${\sf D}$};
\pwdisks{1.8}{115.32/27.85,52.97/34.85}
\node[ipel] at (57.88,40.53) {${\sf H}$};
\node[ipel] at (93.13,26.11) {${\sf P}$};
\node[ipel] at (18.88,16.26) {$p_{1}$};
\node[ipel] at (53.48,25.11) {${\sf P}$};}
\pwdeffig{IB23b}{%
\useasboundingbox (0,0) rectangle (160.4,61.95);
\path[fill=pwPencilFill] (72.8,44.99)..controls(69.21,48.11)and(69.85,48.8)..(72.37,49.14)..controls(74.89,49.49)and(79.3,49.48)..(84.43,49.17)..controls(89.57,48.87)and(95.43,48.27)..(98.23,46.33)..controls(101.03,44.39)and(100.77,41.12)..(102.92,38.46)..controls(105.07,35.8)and(109.62,33.75)..(113.12,32.5)..controls(116.62,31.24)and(119.07,30.78)..(120.16,30.65)..controls(121.25,30.52)and(120.99,30.72)..(116.07,30.8)..controls(111.15,30.88)and(101.58,30.84)..(92.89,33.59)..controls(84.2,36.34)and(76.39,41.87)..(72.8,44.99)--cycle;
\path[fill=pwZone] (69.75,30.04)..controls(69.8,25.03)and(69.32,21.25)..(69.04,18.8)..controls(68.76,16.34)and(68.67,15.23)..(74.16,14.52)..controls(79.65,13.81)and(90.71,13.52)..(98.93,15)..controls(107.14,16.48)and(112.51,19.75)..(115.57,22.6)..controls(118.63,25.45)and(119.39,27.88)..(119.75,28.99)..controls(120.12,30.1)and(120.09,29.89)..(116.39,29.23)..controls(112.69,28.56)and(105.31,27.44)..(98.68,27.56)..controls(92.05,27.68)and(86.16,29.04)..(81.32,32.59)..controls(76.48,36.13)and(72.69,41.85)..(70.73,44.7)..controls(68.77,47.55)and(68.64,47.53)..(68.87,44.4)..controls(69.1,41.27)and(69.69,35.04)..(69.75,30.04)--cycle;
\path[fill=pwLock] (68.51,47.98)..controls(64.72,53.65)and(65.29,55.81)..(66.55,57.02)..controls(67.81,58.23)and(69.78,58.5)..(70.43,56.98)..controls(71.09,55.46)and(70.44,52.14)..(68.77,48.37);
\path[fill=pwDoorAny] (119.94,43.31)..controls(116.97,40.94)and(114.82,37.91)..(114.93,35.51)..controls(115.04,33.1)and(117.41,31.32)..(118.6,30.44)..controls(119.79,29.55)and(119.79,29.55)..(123.29,30.77)..controls(126.8,32)and(133.8,34.46)..(135.58,37.71)..controls(137.36,40.97)and(133.92,45.03)..(130.3,46.2)..controls(126.69,47.38)and(122.91,45.68)..(119.94,43.31)--cycle;
\path[fill=pwSeq] (106.79,46.37)..controls(108.9,45.84)and(112.36,43.9)..(113.13,41.91)..controls(113.9,39.92)and(111.98,37.88)..(109.74,37.66)..controls(107.5,37.44)and(104.93,39.05)..(103.77,40.6)..controls(102.61,42.16)and(102.86,43.66)..(103.38,44.85)..controls(103.89,46.04)and(104.67,46.91)..(106.79,46.37)--cycle;
\path[fill=pwSeq] (42.57,44.84)..controls(43.95,45.5)and(45.63,46.22)..(47.51,45.69)..controls(49.4,45.16)and(51.5,43.37)..(50.65,41.34)..controls(49.8,39.31)and(46.01,37.05)..(43.58,37.29)..controls(41.15,37.54)and(40.09,40.29)..(40.1,41.96)..controls(40.1,43.62)and(41.19,44.19)..(42.57,44.84)--cycle;
\path[fill=pwDoorAny] (25.03,45.32)..controls(22.47,42.54)and(21.3,38.13)..(22.72,35.27)..controls(24.13,32.4)and(28.13,31.06)..(30.13,30.4)..controls(32.13,29.73)and(32.13,29.73)..(33.58,30.6)..controls(35.03,31.47)and(37.92,33.2)..(38.48,36.65)..controls(39.03,40.1)and(37.25,45.26)..(34.39,47.26)..controls(31.53,49.26)and(27.59,48.1)..(25.03,45.32)--cycle;
\path[fill=pwSeq] (44.25,25.56)..controls(47.79,24.3)and(52.03,22.77)..(55.96,21.94)..controls(59.89,21.12)and(63.5,21)..(65.92,19.41)..controls(68.34,17.82)and(69.57,14.76)..(63.74,14.67)..controls(57.91,14.59)and(45.02,17.48)..(39.07,20.33)..controls(33.12,23.18)and(34.11,25.99)..(36.01,26.9)..controls(37.91,27.81)and(40.72,26.82)..(44.25,25.56)--cycle;
\path[fill=pwPencilFill] (46.28,35.22)..controls(49.56,36.87)and(51,38.35)..(51.74,40.47)..controls(52.48,42.6)and(52.51,45.37)..(55.18,46.79)..controls(57.85,48.22)and(63.16,48.3)..(65.84,48.45)..controls(68.52,48.61)and(68.57,48.82)..(67.51,45.51)..controls(66.45,42.19)and(64.27,35.33)..(58.29,32.16)..controls(52.31,28.98)and(42.53,29.48)..(37.64,29.72)..controls(32.76,29.96)and(32.78,29.94)..(35.34,30.84)..controls(37.9,31.74)and(43.01,33.56)..(46.28,35.22)--cycle;
\draw[ipeheavier] (32.22,29.68)..controls(36.22,13.68)and(112.43,13.82)..(119.97,29.83);
\draw[ipeheavier] (32.14,29.96)..controls(44.22,53.68)and(112.28,53.64)..(120.07,29.88);
\node[pwpole] at (32.45,29.86) {};
\node[ipel] at (35.3,13.36) {${\sf S}$};
\node[ipel] at (124.07,26.72) {$p_{2}$};
\node[pwpole] at (119.83,29.92) {};
\pwdisks{1.8}{68.59/17.68}
\node[ipel] at (26.17,37.26) {${\sf D}$};
\pwdisks{1.8}{38.75/37.54}
\node[ipel] at (38.1,46.46) {${\sf S}$};
\node[ipel] at (123.2,36.4) {${\sf D}$};
\pwdisks{1.8}{115.32/37.4,52.97/44.4}
\node[ipel] at (85.7,4.73) {${\sf seq}_{\geq 1}({\sf LHS})$};
\pwdisks{1.8}{69.2/47.78}
\node[ipel] at (71.86,51.78) {${\sf H}$};
\pwdisks{1.8}{99.69/44.85}
\node[ipel] at (89.29,37.04) {${\sf P}$};
\node[ipel] at (110.53,47.06) {${\sf S}$};
\node[ipel] at (17.7,25.59) {$p_{1}$};
\node[ipel] at (53.18,33.18) {${\sf P}$};}
\pwdeffig{IB23ci}{%
\useasboundingbox (0,0) rectangle (112.95,54.05);
\path[fill=pwSeq] (85.28,19.05)..controls(85.99,19.26)and(86.96,18.74)..(87.82,17.37)..controls(88.69,15.99)and(89.45,13.75)..(89.04,12.6)..controls(88.64,11.46)and(87.08,11.4)..(85.99,12.31)..controls(84.91,13.23)and(84.3,15.11)..(84.22,16.52)..controls(84.14,17.92)and(84.58,18.85)..(85.28,19.05)--cycle;
\path[fill=pwSeq] (32.12,40.26)..controls(32.89,40.76)and(33.5,40.93)..(34.13,39.6)..controls(34.75,38.27)and(35.39,35.44)..(34.93,33.99)..controls(34.47,32.55)and(32.9,32.49)..(31.82,33.4)..controls(30.73,34.32)and(30.13,36.2)..(30.28,37.56)..controls(30.44,38.92)and(31.36,39.75)..(32.12,40.26)--cycle;
\path[fill=pwDoorTrivial] (93.96,24.85)..controls(90.3,24.87)and(88.27,22.25)..(89.37,19.39)..controls(90.46,16.54)and(94.7,13.46)..(97.13,11.9)..controls(99.56,10.34)and(100.19,10.31)..(101.31,10.85)..controls(102.43,11.39)and(104.03,12.51)..(105.26,14.04)..controls(106.49,15.58)and(107.35,17.54)..(105.13,19.85)..controls(102.91,22.16)and(97.62,24.82)..(93.96,24.85)--cycle;
\path[fill=pwDoor] (17.33,40.61)..controls(15.13,38.06)and(13.96,33.66)..(15.38,30.79)..controls(16.79,27.92)and(20.79,26.59)..(22.79,25.92)..controls(24.79,25.26)and(24.79,25.26)..(25.94,25.36)..controls(27.08,25.46)and(29.37,25.66)..(29.57,28.88)..controls(29.77,32.09)and(27.88,38.31)..(25.32,41.08)..controls(22.76,43.84)and(19.53,43.16)..(17.33,40.61)--cycle;
\path[fill=pwSeq] (70.51,16.9)..controls(71.86,17.01)and(72.48,17.04)..(73.05,16.08)..controls(73.62,15.12)and(74.13,13.18)..(72.83,12.03)..controls(71.53,10.88)and(68.41,10.53)..(66.81,11.39)..controls(65.21,12.25)and(65.12,14.32)..(66.11,15.46)..controls(67.1,16.59)and(69.17,16.79)..(70.51,16.9)--cycle;
\path[fill=pwLock] (76.16,15.15)..controls(80.48,8.84)and(79.04,6.47)..(77.53,5.8)..controls(76.02,5.12)and(74.44,6.12)..(73.9,7.45)..controls(73.37,8.78)and(73.88,10.43)..(75.88,14.77);
\path[fill=pwZone] (57.96,22.28)..controls(56.78,18.69)and(55.15,16.3)..(54.19,15.09)..controls(53.24,13.88)and(52.95,13.86)..(53.07,13.3)..controls(53.2,12.75)and(53.74,11.65)..(54.8,11.14)..controls(55.86,10.62)and(57.43,10.68)..(58.71,10.66)..controls(59.99,10.64)and(60.97,10.53)..(61.84,11.19)..controls(62.71,11.84)and(63.47,13.26)..(64.09,14.96)..controls(64.71,16.66)and(65.19,18.63)..(65.94,21.11)..controls(66.69,23.58)and(67.7,26.56)..(68.02,29.97)..controls(68.34,33.38)and(67.96,37.21)..(67.77,39.07)..controls(67.57,40.93)and(67.55,40.82)..(67.42,41.32)..controls(67.3,41.83)and(67.08,42.94)..(66.07,43.33)..controls(65.06,43.72)and(63.27,43.39)..(62.15,43.3)..controls(61.03,43.21)and(60.59,43.37)..(59.91,43.11)..controls(59.24,42.85)and(58.34,42.18)..(58.43,40.84)..controls(58.52,39.49)and(59.58,37.47)..(59.74,34.07)..controls(59.9,30.67)and(59.15,25.88)..(57.96,22.28)--cycle;
\path[fill=pwCrossFill] (52.36,14.45)..controls(51.74,16.15)and(50.47,19.67)..(50.82,23.23)..controls(51.17,26.78)and(53.14,30.39)..(54.61,33.49)..controls(56.09,36.58)and(57.08,39.17)..(57.55,40.45)..controls(58.02,41.73)and(57.97,41.71)..(57.94,41.69)..controls(57.91,41.66)and(57.9,41.62)..(57.79,40.19)..controls(57.67,38.75)and(57.46,35.93)..(56.93,32.73)..controls(56.39,29.53)and(55.54,25.95)..(54.82,22.59)..controls(54.11,19.24)and(53.53,16.1)..(53.25,14.48)..controls(52.97,12.85)and(52.98,12.75)..(52.36,14.45)--cycle;
\path[fill=pwSeq] (53.33,43.85)..controls(54.89,43.91)and(55.96,43.83)..(56.72,42.86)..controls(57.49,41.89)and(57.96,40.03)..(56.44,38.93)..controls(54.91,37.84)and(51.4,37.5)..(49.6,38.37)..controls(47.8,39.24)and(47.71,41.32)..(48.7,42.45)..controls(49.69,43.59)and(51.76,43.79)..(53.33,43.85)--cycle;
\path[fill=pwPencilFill] (74.62,22.15)..controls(74.39,19.84)and(74.95,17.25)..(75.45,15.64)..controls(75.94,14.04)and(76.37,13.42)..(77.64,13.32)..controls(78.92,13.23)and(81.04,13.65)..(81.86,14.89)..controls(82.67,16.12)and(82.18,18.17)..(82.31,19.51)..controls(82.44,20.85)and(83.2,21.48)..(85.16,22.31)..controls(87.12,23.13)and(90.28,24.15)..(91.73,24.76)..controls(93.18,25.37)and(92.92,25.57)..(90.16,26.11)..controls(87.4,26.66)and(82.16,27.56)..(79.02,27)..controls(75.88,26.45)and(74.85,24.45)..(74.62,22.15)--cycle;
\path[fill=pwLock] (45.73,39.8)..controls(41.19,45.96)and(42.55,48.37)..(44.03,49.1)..controls(45.52,49.83)and(47.14,48.89)..(47.72,47.58)..controls(48.3,46.27)and(47.84,44.6)..(45.99,40.19);
\path[fill=pwSeq] (36.8,20.98)..controls(40.33,19.72)and(44.58,18.19)..(47.1,17.36)..controls(49.61,16.53)and(50.39,16.41)..(51.37,15.16)..controls(52.35,13.92)and(53.55,11.55)..(49.13,11.47)..controls(44.72,11.38)and(34.69,13.59)..(30.18,16.1)..controls(25.67,18.61)and(26.66,21.42)..(28.56,22.33)..controls(30.46,23.24)and(33.27,22.24)..(36.8,20.98)--cycle;
\path[fill=pwPencilFill] (34.74,29.25)..controls(36.97,30.62)and(37.85,32.1)..(38.17,33.61)..controls(38.49,35.12)and(38.25,36.66)..(38.13,37.75)..controls(38,38.85)and(37.99,39.5)..(39.82,40.34)..controls(41.65,41.18)and(45.32,42.22)..(46.4,39.79)..controls(47.47,37.36)and(45.95,31.45)..(42,28.48)..controls(38.05,25.5)and(31.67,25.45)..(28.49,25.42)..controls(25.31,25.38)and(25.33,25.36)..(27.13,25.98)..controls(28.93,26.61)and(32.51,27.87)..(34.74,29.25)--cycle;
\path[fill=pwSeq] (80.82,39.82)..controls(83.71,38.54)and(86.19,36.95)..(88.29,35.45)..controls(90.4,33.95)and(92.13,32.53)..(92.04,31.23)..controls(91.95,29.93)and(90.04,28.75)..(87.84,29.01)..controls(85.65,29.27)and(83.17,30.98)..(80.05,32.28)..controls(76.94,33.59)and(73.2,34.48)..(71.64,36.2)..controls(70.09,37.92)and(70.72,40.46)..(72.68,41.25)..controls(74.65,42.05)and(77.94,41.09)..(80.82,39.82)--cycle;
\draw[ipeheavier] (24.77,25.1)..controls(28.77,9.1)and(88.77,9.1)..(92.77,25.1);
\draw[ipeheavier] (24.69,25.38)..controls(36.77,49.1)and(84.77,45.1)..(92.77,25.1);
\node[pwpole] at (24.99,25.28) {};
\node[pwpole] at (92.65,25.46) {};
\node[ipel] at (12.69,17.38) {$p_{1}$};
\node[ipel] at (95.81,29.53) {$p_{2}$};
\pwdisks{1.8}{38.1/37.88}
\node[ipel] at (39,29.94) {${\sf P}$};
\pwdisks{1.8}{45.87/40.39,57.24/41.71}
\node[ipel] at (49.08,46.13) {${\sf S}_1$};
\pwdisks{1.8}{52.79/13.57,67.78/40.86}
\node[ipel] at (61.08,22.84) {${\sf F}$};
\node[ipel] at (34.65,43.18) {${\sf H}$};
\node[ipel] at (27.05,9.47) {${\sf S}_{1}$};
\node[ipel] at (43.98,20.76) {${\sf L}$};
\node[ipel] at (82.7,38.69) {${\sf S}$};
\pwdisks{1.8}{62.97/13.37}
\node[ipel] at (76.61,18.02) {${\sf P}$};
\pwdisks{1.8}{76.08/14.81}
\node[ipel] at (80.19,4.47) {${\sf H}$};
\node[ipel] at (64.49,3.19) {${\sf S}$};
\pwdisks{1.8}{89.09/19.7}
\node[ipel] at (95.14,14.88) {${\sf D}_0$};
\pwdisks{1.8}{29.14/31.65,81.91/16.38}
\node[ipel] at (26.53,40.68) {${\sf S}$};
\node[ipel] at (89.51,5.6) {${\sf S}$};
\node[ipel] at (14.11,32.99) {${\sf D}^*$};}
\pwdeffig{IB23cii}{%
\useasboundingbox (0,0) rectangle (112.95,54.05);
\path[fill=pwSeq] (85.28,19.05)..controls(85.99,19.26)and(86.96,18.74)..(87.82,17.37)..controls(88.69,15.99)and(89.45,13.75)..(89.04,12.6)..controls(88.64,11.46)and(87.08,11.4)..(85.99,12.31)..controls(84.91,13.23)and(84.3,15.11)..(84.22,16.52)..controls(84.14,17.92)and(84.58,18.85)..(85.28,19.05)--cycle;
\path[fill=pwSeq] (32.12,40.26)..controls(32.89,40.76)and(33.5,40.93)..(34.13,39.6)..controls(34.75,38.27)and(35.39,35.44)..(34.93,33.99)..controls(34.47,32.55)and(32.9,32.49)..(31.82,33.4)..controls(30.73,34.32)and(30.13,36.2)..(30.28,37.56)..controls(30.44,38.92)and(31.36,39.75)..(32.12,40.26)--cycle;
\path[fill=pwDoorTrivial] (93.96,24.85)..controls(90.3,24.87)and(88.27,22.25)..(89.37,19.39)..controls(90.46,16.54)and(94.7,13.46)..(97.13,11.9)..controls(99.56,10.34)and(100.19,10.31)..(101.31,10.85)..controls(102.43,11.39)and(104.03,12.51)..(105.26,14.04)..controls(106.49,15.58)and(107.35,17.54)..(105.13,19.85)..controls(102.91,22.16)and(97.62,24.82)..(93.96,24.85)--cycle;
\path[fill=pwDoor] (17.33,40.61)..controls(15.13,38.06)and(13.96,33.66)..(15.38,30.79)..controls(16.79,27.92)and(20.79,26.59)..(22.79,25.92)..controls(24.79,25.26)and(24.79,25.26)..(25.94,25.36)..controls(27.08,25.46)and(29.37,25.66)..(29.57,28.88)..controls(29.77,32.09)and(27.88,38.31)..(25.32,41.08)..controls(22.76,43.84)and(19.53,43.16)..(17.33,40.61)--cycle;
\path[fill=pwSeq] (70.51,16.9)..controls(71.86,17.01)and(72.48,17.04)..(73.05,16.08)..controls(73.62,15.12)and(74.13,13.18)..(72.83,12.03)..controls(71.53,10.88)and(68.41,10.53)..(66.81,11.39)..controls(65.21,12.25)and(65.12,14.32)..(66.11,15.46)..controls(67.1,16.59)and(69.17,16.79)..(70.51,16.9)--cycle;
\path[fill=pwLock] (76.16,15.15)..controls(80.48,8.84)and(79.04,6.47)..(77.53,5.8)..controls(76.02,5.12)and(74.44,6.12)..(73.9,7.45)..controls(73.37,8.78)and(73.88,10.43)..(75.88,14.77);
\path[fill=pwPencilFill] (74.62,22.15)..controls(74.39,19.84)and(74.95,17.25)..(75.45,15.64)..controls(75.94,14.04)and(76.37,13.42)..(77.64,13.32)..controls(78.92,13.23)and(81.04,13.65)..(81.86,14.89)..controls(82.67,16.12)and(82.18,18.17)..(82.31,19.51)..controls(82.44,20.85)and(83.2,21.48)..(85.16,22.31)..controls(87.12,23.13)and(90.28,24.15)..(91.73,24.76)..controls(93.18,25.37)and(92.92,25.57)..(90.16,26.11)..controls(87.4,26.66)and(82.16,27.56)..(79.02,27)..controls(75.88,26.45)and(74.85,24.45)..(74.62,22.15)--cycle;
\path[fill=pwLock] (45.73,39.8)..controls(41.19,45.96)and(42.55,48.37)..(44.03,49.1)..controls(45.52,49.83)and(47.14,48.89)..(47.72,47.58)..controls(48.3,46.27)and(47.84,44.6)..(45.99,40.19);
\path[fill=pwSeq] (36.8,20.98)..controls(40.33,19.72)and(44.58,18.19)..(47.1,17.36)..controls(49.61,16.53)and(50.39,16.41)..(51.37,15.16)..controls(52.35,13.92)and(53.55,11.55)..(49.13,11.47)..controls(44.72,11.38)and(34.69,13.59)..(30.18,16.1)..controls(25.67,18.61)and(26.66,21.42)..(28.56,22.33)..controls(30.46,23.24)and(33.27,22.24)..(36.8,20.98)--cycle;
\path[fill=pwPencilFill] (34.74,29.25)..controls(36.97,30.62)and(37.85,32.1)..(38.17,33.61)..controls(38.49,35.12)and(38.25,36.66)..(38.13,37.75)..controls(38,38.85)and(37.99,39.5)..(39.82,40.34)..controls(41.65,41.18)and(45.32,42.22)..(46.4,39.79)..controls(47.47,37.36)and(45.95,31.45)..(42,28.48)..controls(38.05,25.5)and(31.67,25.45)..(28.49,25.42)..controls(25.31,25.38)and(25.33,25.36)..(27.13,25.98)..controls(28.93,26.61)and(32.51,27.87)..(34.74,29.25)--cycle;
\path[fill=pwSeq] (80.82,39.82)..controls(83.71,38.54)and(86.19,36.95)..(88.29,35.45)..controls(90.4,33.95)and(92.13,32.53)..(92.04,31.23)..controls(91.95,29.93)and(90.04,28.75)..(87.84,29.01)..controls(85.65,29.27)and(83.17,30.98)..(80.05,32.28)..controls(76.94,33.59)and(73.2,34.48)..(71.64,36.2)..controls(70.09,37.92)and(70.72,40.46)..(72.68,41.25)..controls(74.65,42.05)and(77.94,41.09)..(80.82,39.82)--cycle;
\path[fill=pwZone] plot[smooth cycle, tension=0.7] coordinates {(47.6,42.0) (53,43.6) (60,44.0) (66.3,43.4) (68.9,40.6) (67.9,33) (66.0,24) (64.6,16.5) (63.9,11.9) (59,10.5) (55,11.0) (53.6,14.5) (51.6,22) (49.6,31) (48.1,38.5)};
\path[fill=pwCrossFill] (52.13,14.53)..controls(51.28,16.31)and(49.55,19.97)..(48.81,23.83)..controls(48.07,27.68)and(48.31,31.73)..(48,34.55)..controls(47.69,37.38)and(46.83,38.98)..(46.38,39.82)..controls(45.94,40.67)and(45.91,40.75)..(45.93,40.84)..controls(45.95,40.93)and(46.02,41.02)..(47.2,39.64)..controls(48.38,38.27)and(50.67,35.43)..(51.79,32.7)..controls(52.9,29.97)and(52.85,27.35)..(52.85,24.08)..controls(52.85,20.81)and(52.9,16.89)..(52.93,14.87)..controls(52.97,12.85)and(52.98,12.75)..(52.13,14.53)--cycle;
\draw[ipeheavier] (24.77,25.1)..controls(28.77,9.1)and(88.77,9.1)..(92.77,25.1);
\draw[ipeheavier] (24.69,25.38)..controls(36.77,49.1)and(84.77,45.1)..(92.77,25.1);
\node[pwpole] at (24.99,25.28) {};
\node[pwpole] at (92.65,25.46) {};
\node[ipel] at (12.69,17.38) {$p_{1}$};
\node[ipel] at (95.81,29.53) {$p_{2}$};
\pwdisks{1.8}{38.1/37.88}
\node[ipel] at (39,29.94) {${\sf P}$};
\pwdisks{1.8}{45.87/40.39}
\pwdisks{1.8}{52.79/13.57,67.78/40.86}
\node[ipel] at (59.5,24.5) {${\sf F}$};
\node[ipel] at (34.65,43.18) {${\sf H}$};
\node[ipel] at (27.05,9.47) {${\sf S}_{1}$};
\node[ipel] at (43.98,20.76) {${\sf L}$};
\node[ipel] at (82.7,38.69) {${\sf S}$};
\pwdisks{1.8}{62.97/13.37}
\node[ipel] at (76.61,18.02) {${\sf P}$};
\pwdisks{1.8}{76.08/14.81}
\node[ipel] at (80.19,4.47) {${\sf H}$};
\node[ipel] at (64.49,3.19) {${\sf S}$};
\pwdisks{1.8}{89.09/19.7}
\node[ipel] at (95.14,14.88) {${\sf D}_0$};
\pwdisks{1.8}{29.14/31.65,81.91/16.38}
\node[ipel] at (26.53,40.68) {${\sf S}$};
\node[ipel] at (89.51,5.6) {${\sf S}$};
\node[ipel] at (14.11,32.99) {${\sf D}^*$};}
\pwdeffig{IB23ciii}{%
\useasboundingbox (0,0) rectangle (112.95,53.26);
\path[fill=pwSeq] (86.82,20.41)..controls(87.66,19.94)and(88.74,18.59)..(89.04,17.45)..controls(89.34,16.31)and(88.86,15.39)..(87.93,15.36)..controls(86.99,15.33)and(85.61,16.2)..(85.02,17.13)..controls(84.42,18.06)and(84.61,19.06)..(85,19.76)..controls(85.39,20.47)and(85.98,20.88)..(86.82,20.41)--cycle;
\path[fill=pwSeq] (32.47,38.65)..controls(33.63,38.43)and(34.98,37.74)..(35.34,36.54)..controls(35.7,35.34)and(35.07,33.64)..(33.83,33)..controls(32.59,32.36)and(30.74,32.79)..(29.9,33.86)..controls(29.05,34.94)and(29.22,36.67)..(29.78,37.65)..controls(30.35,38.63)and(31.31,38.87)..(32.47,38.65)--cycle;
\path[fill=pwDoorTrivial] (93.9,25.41)..controls(90.44,25.82)and(88.82,23.97)..(89.92,21.12)..controls(91.02,18.26)and(94.84,14.41)..(97.06,12.46)..controls(99.29,10.52)and(99.92,10.49)..(101.04,11.03)..controls(102.15,11.57)and(103.76,12.69)..(104.99,14.22)..controls(106.22,15.76)and(107.07,17.72)..(104.86,20.03)..controls(102.64,22.34)and(97.35,25)..(93.9,25.41)--cycle;
\path[fill=pwDoor] (16.44,40.93)..controls(14.86,38.24)and(13.69,33.84)..(15.1,30.97)..controls(16.52,28.1)and(20.52,26.77)..(22.52,26.1)..controls(24.52,25.44)and(24.52,25.44)..(25.71,26.1)..controls(26.91,26.76)and(29.29,28.08)..(28.88,31.43)..controls(28.46,34.78)and(25.24,40.15)..(22.63,42.36)..controls(20.02,44.56)and(18.03,43.61)..(16.44,40.93)--cycle;
\path[fill=pwSeq] (82.56,38.9)..controls(85.27,37.86)and(88.41,35.58)..(89.97,33.2)..controls(91.53,30.82)and(91.53,28.35)..(89.23,28.12)..controls(86.94,27.89)and(82.36,29.9)..(79.65,32.18)..controls(76.94,34.45)and(76.09,36.99)..(76.82,38.36)..controls(77.55,39.73)and(79.84,39.94)..(82.56,38.9)--cycle;
\path[fill=pwPencilFill] (76.12,23.03)..controls(75.49,21.76)and(75.39,20.53)..(74.94,18.74)..controls(74.49,16.95)and(73.69,14.61)..(74.63,13.6)..controls(75.57,12.59)and(78.24,12.92)..(79.99,13.41)..controls(81.75,13.89)and(82.58,14.54)..(82.65,16.17)..controls(82.72,17.79)and(82.02,20.39)..(83.49,22.12)..controls(84.97,23.85)and(88.61,24.71)..(90.45,25.12)..controls(92.29,25.53)and(92.33,25.5)..(90.13,25.73)..controls(87.93,25.96)and(83.49,26.45)..(80.69,26.04)..controls(77.9,25.62)and(76.74,24.31)..(76.12,23.03)--cycle;
\path[fill=pwCrossFill] (52.13,14.53)..controls(51.28,16.31)and(49.55,19.97)..(48.81,23.83)..controls(48.07,27.68)and(48.31,31.73)..(48,34.55)..controls(47.69,37.38)and(46.83,38.98)..(46.38,39.82)..controls(45.94,40.67)and(45.91,40.75)..(45.93,40.84)..controls(45.95,40.93)and(46.02,41.02)..(47.2,39.64)..controls(48.38,38.27)and(50.67,35.43)..(51.79,32.7)..controls(52.9,29.97)and(52.85,27.35)..(52.85,24.08)..controls(52.84,20.81)and(52.9,16.89)..(52.93,14.87)..controls(52.97,12.85)and(52.98,12.75)..(52.13,14.53)--cycle;
\path[fill=pwZone] (54.82,23.47)..controls(54.75,19.75)and(54.14,16.83)..(53.69,15.35)..controls(53.24,13.88)and(52.95,13.86)..(53.07,13.3)..controls(53.2,12.75)and(53.74,11.65)..(54.8,11.14)..controls(55.86,10.62)and(57.43,10.68)..(60.47,10.91)..controls(63.51,11.13)and(68.02,11.51)..(70.59,12.06)..controls(73.16,12.6)and(73.79,13.3)..(74.06,13.57)..controls(74.33,13.84)and(74.24,13.67)..(73.63,15.77)..controls(73.03,17.87)and(71.91,22.24)..(71.72,26.65)..controls(71.52,31.05)and(72.25,35.48)..(72.74,37.7)..controls(73.22,39.91)and(73.47,39.91)..(72.93,40.41)..controls(72.38,40.91)and(71.04,41.92)..(68.77,42.53)..controls(66.5,43.15)and(63.31,43.37)..(59.69,43.4)..controls(56.07,43.43)and(52.03,43.25)..(49.76,42.81)..controls(47.5,42.37)and(47,41.65)..(46.78,41.25)..controls(46.57,40.85)and(46.63,40.76)..(47.87,39.98)..controls(49.12,39.19)and(51.53,37.7)..(52.98,34.7)..controls(54.42,31.7)and(54.9,27.18)..(54.82,23.47)--cycle;
\path[fill=pwLock] (45.73,39.8)..controls(41.19,45.96)and(42.55,48.37)..(44.03,49.1)..controls(45.52,49.83)and(47.14,48.89)..(47.72,47.58)..controls(48.3,46.27)and(47.84,44.6)..(45.99,40.19);
\path[fill=pwSeq] (36.8,20.98)..controls(40.33,19.72)and(44.58,18.19)..(47.1,17.36)..controls(49.61,16.53)and(50.39,16.41)..(51.37,15.16)..controls(52.35,13.92)and(53.54,11.55)..(49.13,11.47)..controls(44.72,11.38)and(34.69,13.59)..(30.18,16.1)..controls(25.67,18.61)and(26.66,21.42)..(28.56,22.33)..controls(30.46,23.24)and(33.27,22.24)..(36.8,20.98)--cycle;
\path[fill=pwPencilFill] (34.74,29.25)..controls(36.97,30.62)and(37.85,32.1)..(38.17,33.61)..controls(38.49,35.12)and(38.25,36.66)..(38.13,37.75)..controls(38,38.85)and(37.99,39.5)..(39.82,40.34)..controls(41.65,41.18)and(45.32,42.22)..(46.4,39.79)..controls(47.47,37.36)and(45.95,31.45)..(42,28.48)..controls(38.05,25.5)and(31.67,25.45)..(28.49,25.42)..controls(25.31,25.38)and(25.33,25.36)..(27.13,25.98)..controls(28.93,26.61)and(32.51,27.87)..(34.74,29.25)--cycle;
\draw[ipeheavier] (24.77,25.1)..controls(28.77,9.1)and(88.77,9.1)..(92.77,25.1);
\draw[ipeheavier] (24.69,25.38)..controls(36.77,49.1)and(84.77,45.1)..(92.77,25.1);
\node[pwpole] at (24.99,25.28) {};
\node[pwpole] at (92.65,25.46) {};
\node[ipel] at (12.69,17.38) {$p_{1}$};
\node[ipel] at (95.81,29.53) {$p_{2}$};
\pwdisks{1.8}{74.11/14.23,38.1/37.88}
\node[ipel] at (39,29.94) {${\sf P}$};
\pwdisks{1.8}{45.87/40.39,52.79/13.57}
\node[ipel] at (34.65,43.18) {${\sf H}$};
\pwdisks{1.8}{73.42/39.62}
\node[ipel] at (27.85,8.78) {${\sf S}_{1}$};
\node[ipel] at (42.75,20.61) {${\sf L}$};
\pwdisks{1.8}{82.38/16.59}
\node[ipel] at (76.53,18.11) {${\sf P}$};
\node[ipel] at (56.88,24.21) {${\sf F}^+$};
\node[ipel] at (87.4,36.17) {${\sf S}$};
\pwdisks{1.8}{28.51/31.28,89.94/20.78}
\node[ipel] at (26.47,39.6) {${\sf S}$};
\node[ipel] at (87.47,8.43) {${\sf S}$};
\node[ipel] at (14.65,31.65) {${\sf D}^*$};
\node[ipel] at (94.79,15.35) {${\sf D}_0$};}
\pwdeffig{IB23civ}{%
\useasboundingbox (0,0) rectangle (112.95,53.26);
\path[fill=pwSeq] (89.41,18.28)..controls(90.03,17.28)and(89.74,16.2)..(89.16,15.53)..controls(88.58,14.85)and(87.72,14.58)..(86.98,14.58)..controls(86.24,14.58)and(85.62,14.85)..(85.2,15.57)..controls(84.78,16.29)and(84.56,17.47)..(84.67,18.46)..controls(84.79,19.46)and(85.25,20.28)..(86.25,20.24)..controls(87.25,20.19)and(88.79,19.28)..(89.41,18.28)--cycle;
\path[fill=pwSeq] (34.76,36.55)..controls(35.59,35.65)and(35.58,34.35)..(35.04,33.52)..controls(34.51,32.7)and(33.45,32.34)..(32.31,32.47)..controls(31.16,32.6)and(29.94,33.21)..(29.32,33.95)..controls(28.7,34.68)and(28.68,35.55)..(28.98,36.31)..controls(29.29,37.08)and(29.92,37.76)..(31.08,37.85)..controls(32.24,37.94)and(33.92,37.44)..(34.76,36.55)--cycle;
\path[fill=pwDoorTrivial] (93.96,25.16)..controls(90.63,25.43)and(89.24,23.31)..(90.34,20.45)..controls(91.44,17.6)and(95.02,14.02)..(97.13,12.22)..controls(99.24,10.41)and(99.87,10.38)..(100.99,10.92)..controls(102.1,11.46)and(103.71,12.58)..(104.94,14.11)..controls(106.17,15.65)and(107.02,17.61)..(104.81,19.92)..controls(102.59,22.23)and(97.3,24.89)..(93.96,25.16)--cycle;
\path[fill=pwDoor] (17.18,40.17)..controls(15.67,37.62)and(14.07,33.47)..(15.27,30.73)..controls(16.47,27.99)and(20.47,26.66)..(22.47,25.99)..controls(24.47,25.33)and(24.47,25.33)..(25.59,25.97)..controls(26.71,26.62)and(28.94,27.91)..(28.46,31.13)..controls(27.97,34.35)and(24.75,39.5)..(22.44,41.6)..controls(20.12,43.69)and(18.7,42.72)..(17.18,40.17)--cycle;
\path[fill=pwSeq] (81.04,39.91)..controls(85.27,37.86)and(88.41,35.58)..(89.97,33.2)..controls(91.53,30.82)and(91.53,28.35)..(88.81,28.98)..controls(86.09,29.6)and(80.67,33.31)..(75.8,35.35)..controls(70.93,37.39)and(66.62,37.76)..(65.1,39.19)..controls(63.58,40.62)and(64.86,43.1)..(68.16,43.44)..controls(71.47,43.78)and(76.8,41.96)..(81.04,39.91)--cycle;
\path[fill=pwPencilFill] (56.34,16.18)..controls(52.85,13.59)and(52.97,13.83)..(52.99,13.31)..controls(53,12.8)and(52.92,11.53)..(55.47,11.1)..controls(58.02,10.68)and(63.21,11.09)..(67.93,11.62)..controls(72.65,12.15)and(76.91,12.8)..(79.41,13.41)..controls(81.91,14.02)and(82.66,14.61)..(82.69,16.2)..controls(82.72,17.79)and(82.02,20.39)..(83.49,22.12)..controls(84.97,23.85)and(88.61,24.71)..(90.45,25.12)..controls(92.29,25.53)and(92.33,25.5)..(89.29,26.17)..controls(86.25,26.85)and(80.12,28.22)..(73.52,26.2)..controls(66.91,24.18)and(59.82,18.77)..(56.34,16.18)--cycle;
\path[fill=pwCrossFill] (52.55,14.65)..controls(52.11,16.55)and(51.23,20.46)..(51.53,23.81)..controls(51.83,27.16)and(53.32,29.96)..(55.1,32.76)..controls(56.88,35.56)and(58.95,38.35)..(60.08,39.74)..controls(61.21,41.13)and(61.41,41.11)..(61.49,41.15)..controls(61.56,41.19)and(61.53,41.29)..(61.51,40.22)..controls(61.5,39.16)and(61.51,36.92)..(60.67,33.76)..controls(59.83,30.61)and(58.13,26.52)..(56.7,22.9)..controls(55.27,19.28)and(54.11,16.12)..(53.54,14.49)..controls(52.97,12.85)and(52.98,12.75)..(52.55,14.65)--cycle;
\path[fill=pwSeq] (36.8,20.98)..controls(40.33,19.72)and(44.58,18.19)..(47.1,17.36)..controls(49.61,16.53)and(50.39,16.41)..(51.37,15.16)..controls(52.35,13.92)and(53.55,11.55)..(49.13,11.47)..controls(44.71,11.38)and(34.69,13.59)..(30.18,16.1)..controls(25.67,18.61)and(26.66,21.42)..(28.56,22.33)..controls(30.46,23.24)and(33.27,22.24)..(36.8,20.98)--cycle;
\path[fill=pwPencilFill] (34.74,29.25)..controls(36.97,30.62)and(37.85,32.1)..(38.17,33.61)..controls(38.49,35.12)and(38.25,36.66)..(38.13,37.75)..controls(38,38.85)and(37.99,39.5)..(40.55,40.44)..controls(43.11,41.39)and(48.25,42.63)..(52.12,43.13)..controls(55.99,43.64)and(58.6,43.39)..(59.88,43.03)..controls(61.15,42.66)and(61.1,42.16)..(58.13,39.12)..controls(55.16,36.07)and(49.27,30.47)..(43.32,27.75)..controls(37.36,25.04)and(31.32,25.22)..(28.32,25.3)..controls(25.31,25.38)and(25.33,25.36)..(27.13,25.98)..controls(28.93,26.61)and(32.51,27.87)..(34.74,29.25)--cycle;
\draw[ipeheavier] (24.77,25.1)..controls(28.77,9.1)and(88.77,9.1)..(92.77,25.1);
\draw[ipeheavier] (24.69,25.38)..controls(36.77,49.1)and(84.77,45.1)..(92.77,25.1);
\node[pwpole] at (24.99,25.28) {};
\node[pwpole] at (92.65,25.46) {};
\node[ipel] at (12.69,17.38) {$p_{1}$};
\node[ipel] at (95.81,29.53) {$p_{2}$};
\pwdisks{1.8}{38.1/37.88,52.79/13.57}
\node[ipel] at (27.85,8.78) {${\sf S}_{1}$};
\pwdisks{1.8}{82.38/16.59}
\node[ipel] at (87.4,36.17) {${\sf S}$};
\node[ipel] at (61.08,25.21) {${\sf L}$};
\path[fill=pwLock] (61.27,42.11)..controls(56.73,48.27)and(58.08,50.68)..(59.57,51.41)..controls(61.05,52.14)and(62.67,51.19)..(63.25,49.88)..controls(63.83,48.57)and(63.38,46.9)..(61.53,42.5);
\pwdisks{1.8}{61.14/41.45}
\node[ipel] at (41.31,31) {${\sf P}$};
\node[ipel] at (70.44,17.14) {${\sf P}$};
\node[ipel] at (64.29,45.22) {${\sf H}$};
\pwdisks{1.8}{28.32/31.06,90.39/20.86}
\node[ipel] at (86.72,6.77) {${\sf S}$};
\node[ipel] at (27.23,38.34) {${\sf S}$};
\node[ipel] at (14.29,32.79) {${\sf D}^*$};
\node[ipel] at (94.17,14.91) {${\sf D}_0$};}
\pwdeffig{IB31a}{%
\useasboundingbox (0,0) rectangle (112.85,55.27);
\path[fill=pwDoor] (91.46,24.16)..controls(89.24,22.9)and(85.58,20.18)..(83.76,18.68)..controls(81.94,17.18)and(81.97,16.9)..(82.56,14.97)..controls(83.15,13.04)and(84.3,9.45)..(88.74,8.87)..controls(93.18,8.29)and(100.9,10.7)..(102.52,13.89)..controls(104.15,17.09)and(99.68,21.05)..(97.06,23.14)..controls(94.45,25.22)and(93.68,25.42)..(91.46,24.16)--cycle;
\path[fill=pwSeq] (70.99,17.74)..controls(73.07,18.42)and(76.34,19.4)..(78.26,18.45)..controls(80.18,17.5)and(80.76,14.62)..(78.62,12.63)..controls(76.48,10.65)and(71.61,9.56)..(69.24,10.31)..controls(66.88,11.07)and(67,13.66)..(67.51,15.15)..controls(68.02,16.65)and(68.91,17.05)..(70.99,17.74)--cycle;
\path[fill=pwDoor] (18.57,41.17)..controls(15.88,38.09)and(14.71,33.69)..(16.12,30.82)..controls(17.54,27.95)and(21.54,26.62)..(23.54,25.95)..controls(25.54,25.28)and(25.54,25.28)..(27.3,26.24)..controls(29.07,27.2)and(32.6,29.11)..(33.3,32.86)..controls(33.99,36.6)and(31.85,42.17)..(28.67,44.08)..controls(25.49,46)and(21.27,44.25)..(18.57,41.17)--cycle;
\path[fill=pwSeq] (40.87,44.22)..controls(43.64,45.11)and(46.41,45.42)..(48.46,44.65)..controls(50.51,43.88)and(51.85,42.04)..(50.09,39.83)..controls(48.34,37.63)and(43.49,35.07)..(40.05,35.1)..controls(36.62,35.14)and(34.6,37.76)..(34.97,39.81)..controls(35.35,41.86)and(38.11,43.33)..(40.87,44.22)--cycle;
\path[fill=pwZone] (52.41,38.79)..controls(52.94,35.98)and(53.91,30.37)..(53.35,26.27)..controls(52.79,22.16)and(50.69,19.56)..(49.34,17.67)..controls(47.98,15.78)and(47.36,14.61)..(46.98,14.04)..controls(46.59,13.46)and(46.42,13.48)..(46.81,12.84)..controls(47.2,12.19)and(48.14,10.88)..(50.78,10.35)..controls(53.42,9.82)and(57.76,10.07)..(60.2,10.72)..controls(62.65,11.37)and(63.22,12.43)..(63.8,13.47)..controls(64.37,14.5)and(64.97,15.52)..(65.79,17.85)..controls(66.61,20.18)and(67.66,23.81)..(69.16,26.98)..controls(70.67,30.15)and(72.63,32.85)..(73.52,34.94)..controls(74.41,37.02)and(74.23,38.49)..(74.11,39.35)..controls(73.99,40.22)and(73.93,40.47)..(73.95,40.91)..controls(73.96,41.35)and(74.05,41.99)..(70.65,42.66)..controls(67.25,43.32)and(60.36,44.02)..(56.63,43.86)..controls(52.89,43.69)and(52.31,42.66)..(52.06,42.14)..controls(51.81,41.62)and(51.88,41.6)..(52.41,38.79)--cycle;
\path[fill=pwSeq] (35.02,21.77)..controls(36.78,21.05)and(37.48,20.6)..(39.19,19.75)..controls(40.91,18.9)and(43.64,17.65)..(45.11,15.9)..controls(46.57,14.15)and(46.76,11.89)..(43.15,11.84)..controls(39.53,11.78)and(32.1,13.91)..(28.88,16.39)..controls(25.66,18.86)and(26.65,21.67)..(28.55,22.58)..controls(30.45,23.49)and(33.27,22.5)..(35.02,21.77)--cycle;
\path[fill=pwCrossFill] (45.84,15.48)..controls(45.05,17.02)and(43.43,20.18)..(42.66,23.03)..controls(41.88,25.88)and(41.95,28.43)..(43.76,31.39)..controls(45.57,34.35)and(49.12,37.72)..(50.86,39.45)..controls(52.61,41.18)and(52.54,41.26)..(52.44,41.28)..controls(52.34,41.31)and(52.2,41.27)..(51.85,39.34)..controls(51.49,37.42)and(50.91,33.6)..(50.36,30.39)..controls(49.81,27.18)and(49.3,24.58)..(48.67,21.96)..controls(48.05,19.34)and(47.32,16.71)..(46.97,15.36)..controls(46.61,14.01)and(46.64,13.94)..(45.84,15.48)--cycle;
\path[fill=pwSeq] (84.28,38.96)..controls(87.01,37.38)and(90.93,34.24)..(91.66,31.86)..controls(92.39,29.48)and(89.93,27.86)..(87.09,28.5)..controls(84.25,29.13)and(81.04,32.02)..(79.54,34.42)..controls(78.04,36.81)and(78.26,38.71)..(79.13,39.64)..controls(80.01,40.57)and(81.54,40.54)..(84.28,38.96)--cycle;
\draw[ipeheavier] (24.65,25.1)..controls(28.65,9.1)and(88.65,9.1)..(92.65,25.1);
\draw[ipeheavier] (24.57,25.38)..controls(36.65,49.1)and(84.65,45.1)..(92.65,25.1);
\node[pwpole] at (24.87,25.28) {};
\node[pwpole] at (92.53,25.46) {};
\node[ipel] at (12.57,17.38) {$p_{1}$};
\node[ipel] at (95.69,29.53) {$p_{2}$};
\pwdisks{1.8}{74.46/39.33}
\node[ipel] at (25.02,9.74) {${\sf S}_1$};
\node[ipel] at (56.27,24.3) {${\sf F}$};
\node[ipel] at (83.72,38.76) {${\sf S}$};
\node[ipel] at (36.01,23.57) {${\sf L}$};
\pwdisks{1.8}{51.76/41.08}
\node[ipel] at (33.71,47.34) {${\sf S}_1$};
\pwdisks{1.8}{33.45/35.34,46.64/13.73}
\node[ipel] at (18.76,32.33) {${\sf D}^*$};
\pwdisks{1.8}{63.81/13.29}
\node[ipel] at (76.5,4.11) {${\sf S}$};
\pwdisks{1.8}{82.56/16.67}
\node[ipel] at (88.56,11.65) {${\sf D}^*$};}
\pwdeffig{IB31b}{%
\useasboundingbox (0,0) rectangle (112.85,49.3);
\path[fill=pwDoor] (91.46,24.16)..controls(89.24,22.9)and(85.58,20.18)..(83.76,18.68)..controls(81.94,17.18)and(81.97,16.9)..(82.56,14.97)..controls(83.15,13.04)and(84.3,9.45)..(88.74,8.87)..controls(93.18,8.29)and(100.9,10.7)..(102.52,13.89)..controls(104.15,17.09)and(99.68,21.05)..(97.06,23.14)..controls(94.45,25.22)and(93.68,25.42)..(91.46,24.16)--cycle;
\path[fill=pwSeq] (70.99,17.74)..controls(73.07,18.42)and(76.34,19.4)..(78.26,18.45)..controls(80.18,17.5)and(80.76,14.62)..(78.62,12.63)..controls(76.48,10.65)and(71.61,9.56)..(69.24,10.31)..controls(66.88,11.07)and(67,13.66)..(67.51,15.15)..controls(68.02,16.65)and(68.91,17.05)..(70.99,17.74)--cycle;
\path[fill=pwDoor] (19.5,41.1)..controls(15.88,38.09)and(14.71,33.69)..(16.12,30.82)..controls(17.54,27.95)and(21.54,26.62)..(23.54,25.95)..controls(25.54,25.28)and(25.54,25.28)..(28.63,26.96)..controls(31.72,28.63)and(37.89,31.98)..(39.51,35.65)..controls(41.13,39.33)and(38.18,43.34)..(33.68,44.53)..controls(29.18,45.73)and(23.11,44.11)..(19.5,41.1)--cycle;
\path[fill=pwZone] (47.33,31.08)..controls(48.75,27.49)and(48.67,22.22)..(48.32,19)..controls(47.98,15.78)and(47.36,14.61)..(46.98,14.04)..controls(46.59,13.46)and(46.42,13.48)..(46.81,12.84)..controls(47.2,12.19)and(48.14,10.88)..(50.78,10.35)..controls(53.42,9.82)and(57.76,10.07)..(60.2,10.72)..controls(62.65,11.37)and(63.22,12.43)..(63.8,13.47)..controls(64.37,14.5)and(64.97,15.52)..(65.79,17.85)..controls(66.61,20.18)and(67.66,23.81)..(69.16,26.98)..controls(70.67,30.15)and(72.63,32.85)..(73.52,34.94)..controls(74.41,37.02)and(74.23,38.49)..(74.11,39.35)..controls(73.99,40.22)and(73.93,40.47)..(73.94,40.85)..controls(73.94,41.23)and(74.02,41.75)..(71.53,42.43)..controls(69.04,43.1)and(63.99,43.94)..(58.74,43.89)..controls(53.48,43.83)and(48.01,42.89)..(44.86,41.94)..controls(41.72,40.99)and(40.9,40.03)..(40.49,39.45)..controls(40.08,38.88)and(40.09,38.68)..(41.55,37.62)..controls(43.01,36.57)and(45.92,34.66)..(47.33,31.08)--cycle;
\path[fill=pwSeq] (35.02,21.77)..controls(36.78,21.05)and(37.48,20.6)..(39.19,19.75)..controls(40.91,18.9)and(43.64,17.65)..(45.11,15.9)..controls(46.57,14.15)and(46.76,11.89)..(43.15,11.84)..controls(39.53,11.78)and(32.1,13.91)..(28.88,16.39)..controls(25.66,18.86)and(26.65,21.67)..(28.55,22.58)..controls(30.45,23.49)and(33.27,22.5)..(35.02,21.77)--cycle;
\path[fill=pwCrossFill] (45.81,15.2)..controls(44.98,16.46)and(43.29,19.05)..(42.33,21.76)..controls(41.37,24.46)and(41.14,27.27)..(40.83,30.1)..controls(40.53,32.94)and(40.16,35.79)..(39.99,37.23)..controls(39.81,38.67)and(39.84,38.7)..(39.82,38.69)..controls(39.8,38.68)and(39.73,38.63)..(40.57,37.75)..controls(41.4,36.87)and(43.14,35.16)..(44.5,32.74)..controls(45.87,30.32)and(46.86,27.21)..(47.15,23.98)..controls(47.44,20.75)and(47.01,17.42)..(46.81,15.72)..controls(46.61,14.01)and(46.64,13.94)..(45.81,15.2)--cycle;
\path[fill=pwSeq] (84.28,38.96)..controls(87.01,37.38)and(90.93,34.24)..(91.66,31.86)..controls(92.39,29.48)and(89.93,27.86)..(87.09,28.5)..controls(84.25,29.13)and(81.04,32.02)..(79.54,34.42)..controls(78.04,36.81)and(78.26,38.71)..(79.13,39.64)..controls(80.01,40.57)and(81.54,40.54)..(84.28,38.96)--cycle;
\draw[ipeheavier] (24.65,25.1)..controls(28.65,9.1)and(88.65,9.1)..(92.65,25.1);
\draw[ipeheavier] (24.57,25.38)..controls(36.65,49.1)and(84.65,45.1)..(92.65,25.1);
\node[pwpole] at (24.87,25.28) {};
\node[pwpole] at (92.53,25.46) {};
\node[ipel] at (12.57,17.38) {$p_{1}$};
\node[ipel] at (95.69,29.53) {$p_{2}$};
\pwdisks{1.8}{74.46/39.33}
\node[ipel] at (25.02,9.74) {${\sf S}_1$};
\node[ipel] at (56.27,24.3) {${\sf F}$};
\node[ipel] at (83.72,38.76) {${\sf S}$};
\pwdisks{1.8}{46.64/13.73,63.81/13.29}
\node[ipel] at (76.5,4.11) {${\sf S}$};
\pwdisks{1.8}{82.56/16.67}
\node[ipel] at (88.56,11.65) {${\sf D}^*$};
\pwdisks{1.8}{39.98/38.47}
\node[ipel] at (34.97,23.08) {${\sf L}$};
\node[ipel] at (21.57,34.35) {${\sf D}^*$};}
\pwdeffig{IB31c}{%
\useasboundingbox (0,0) rectangle (213.28,102.3);
\path[fill=pwDoor] (119.93,94.1)..controls(116.31,91.09)and(115.14,86.69)..(116.55,83.82)..controls(117.97,80.95)and(121.97,79.62)..(123.97,78.95)..controls(125.97,78.28)and(125.97,78.28)..(129.06,79.96)..controls(132.15,81.63)and(138.32,84.98)..(139.94,88.66)..controls(141.56,92.33)and(138.61,96.34)..(134.11,97.54)..controls(129.61,98.73)and(123.54,97.11)..(119.93,94.1)--cycle;
\path[fill=pwZone] (147.76,84.08)..controls(149.18,80.49)and(149.1,75.22)..(148.75,72)..controls(148.41,68.78)and(147.79,67.61)..(147.4,67.04)..controls(147.02,66.46)and(146.85,66.48)..(147.24,65.84)..controls(147.63,65.19)and(148.57,63.88)..(153.32,62.89)..controls(158.07,61.89)and(166.64,61.2)..(171.86,60.9)..controls(177.08,60.59)and(178.96,60.67)..(179.45,62.58)..controls(179.95,64.48)and(179.06,68.22)..(178.35,71.3)..controls(177.64,74.38)and(177.11,76.81)..(176.59,79.58)..controls(176.06,82.34)and(175.54,85.45)..(175.19,87.74)..controls(174.84,90.02)and(174.66,91.5)..(174.54,92.36)..controls(174.42,93.22)and(174.36,93.47)..(174.37,93.85)..controls(174.37,94.23)and(174.45,94.75)..(171.96,95.43)..controls(169.47,96.1)and(164.42,96.94)..(159.16,96.89)..controls(153.91,96.83)and(148.43,95.89)..(145.29,94.94)..controls(142.14,93.99)and(141.32,93.03)..(140.92,92.46)..controls(140.51,91.88)and(140.52,91.68)..(141.98,90.63)..controls(143.43,89.57)and(146.34,87.67)..(147.76,84.08)--cycle;
\path[fill=pwSeq] (135.45,74.78)..controls(137.21,74.05)and(137.91,73.6)..(139.62,72.75)..controls(141.34,71.9)and(144.07,70.65)..(145.54,68.9)..controls(147,67.15)and(147.19,64.9)..(143.57,64.84)..controls(139.96,64.78)and(132.53,66.91)..(129.31,69.39)..controls(126.09,71.86)and(127.08,74.67)..(128.98,75.58)..controls(130.88,76.49)and(133.69,75.5)..(135.45,74.78)--cycle;
\path[fill=pwCrossFill] (146.24,68.2)..controls(145.41,69.46)and(143.72,72.06)..(142.76,74.76)..controls(141.8,77.46)and(141.57,80.27)..(141.26,83.11)..controls(140.96,85.94)and(140.59,88.79)..(140.42,90.23)..controls(140.24,91.67)and(140.27,91.7)..(140.25,91.69)..controls(140.23,91.68)and(140.16,91.64)..(140.99,90.76)..controls(141.83,89.88)and(143.57,88.16)..(144.93,85.74)..controls(146.3,83.32)and(147.29,80.21)..(147.58,76.98)..controls(147.86,73.76)and(147.44,70.42)..(147.24,68.72)..controls(147.04,67.01)and(147.07,66.94)..(146.24,68.2)--cycle;
\path[fill=pwSeq] (184.7,91.96)..controls(187.43,90.38)and(191.36,87.24)..(192.09,84.86)..controls(192.82,82.48)and(190.36,80.86)..(187.52,81.5)..controls(184.68,82.13)and(181.47,85.02)..(179.97,87.42)..controls(178.47,89.81)and(178.69,91.71)..(179.56,92.64)..controls(180.44,93.57)and(181.97,93.54)..(184.7,91.96)--cycle;
\draw[ipeheavier] (125.08,78.1)..controls(129.4,63.17)and(170.45,65.32)..(178.54,68.24);
\draw[ipeheavier] (125,78.39)..controls(137.08,102.1)and(185.08,98.1)..(193.08,78.1);
\node[pwpole] at (125.30,78.28) {};
\node[ipel] at (113,70.38) {$p_{1}$};
\node[ipel] at (196.12,82.53) {$p_{2}$};
\pwdisks{1.8}{174.89/92.33}
\node[ipel] at (125.45,62.74) {${\sf S}_1$};
\node[ipel] at (184.15,91.76) {${\sf S}$};
\pwdisks{1.8}{147.07/66.73,140.41/91.47}
\node[ipel] at (135.4,76.08) {${\sf L}$};
\node[ipel] at (122,87.35) {${\sf D}^*$};
\node[ipel] at (159.78,76.06) {${\sf F}$};
\node[ipel] at (188.28,64.76) {${\sf L}^*$};
\path[fill=pwLateral] (191.2,78.07)..controls(189.55,77.52)and(186.32,76.56)..(184.04,74.92)..controls(181.76,73.27)and(180.44,70.94)..(179.92,69.68)..controls(179.41,68.42)and(179.7,68.23)..(181.06,68.49)..controls(182.42,68.74)and(184.83,69.44)..(186.99,71.25)..controls(189.15,73.06)and(191.06,75.98)..(191.98,77.37)..controls(192.9,78.76)and(192.84,78.62)..(191.2,78.07)--cycle;
\pwdisks{1.8}{178.43/68.28}
\node[pwpole] at (192.95,78.46) {};
\path[fill=pwDoor] (7.93,94.1)..controls(4.31,91.09)and(3.14,86.69)..(4.55,83.82)..controls(5.97,80.95)and(9.97,79.62)..(11.97,78.95)..controls(13.97,78.28)and(13.97,78.28)..(17.06,79.96)..controls(20.15,81.63)and(26.32,84.98)..(27.94,88.66)..controls(29.56,92.33)and(26.61,96.34)..(22.11,97.54)..controls(17.61,98.73)and(11.54,97.11)..(7.93,94.1)--cycle;
\path[fill=pwZone] (35.76,84.08)..controls(37.18,80.49)and(37.1,75.22)..(36.75,72)..controls(36.41,68.78)and(35.79,67.61)..(35.4,67.04)..controls(35.02,66.46)and(34.85,66.48)..(35.24,65.84)..controls(35.63,65.19)and(36.57,63.88)..(41.32,62.89)..controls(46.07,61.89)and(54.64,61.2)..(59.86,60.9)..controls(65.08,60.59)and(66.96,60.67)..(67.45,62.58)..controls(67.95,64.48)and(67.06,68.22)..(66.35,71.3)..controls(65.64,74.38)and(65.11,76.81)..(64.59,79.58)..controls(64.06,82.34)and(63.54,85.45)..(63.19,87.74)..controls(62.84,90.02)and(62.66,91.5)..(62.54,92.36)..controls(62.42,93.22)and(62.36,93.47)..(62.37,93.85)..controls(62.37,94.23)and(62.45,94.75)..(59.96,95.43)..controls(57.47,96.1)and(52.42,96.94)..(47.16,96.89)..controls(41.91,96.83)and(36.43,95.89)..(33.29,94.94)..controls(30.14,93.99)and(29.32,93.03)..(28.92,92.46)..controls(28.51,91.88)and(28.52,91.68)..(29.98,90.63)..controls(31.43,89.57)and(34.34,87.67)..(35.76,84.08)--cycle;
\path[fill=pwSeq] (23.45,74.78)..controls(25.21,74.05)and(25.91,73.6)..(27.62,72.75)..controls(29.34,71.9)and(32.07,70.65)..(33.54,68.9)..controls(35,67.15)and(35.19,64.9)..(31.57,64.84)..controls(27.96,64.78)and(20.53,66.91)..(17.31,69.39)..controls(14.09,71.86)and(15.08,74.67)..(16.98,75.58)..controls(18.88,76.49)and(21.69,75.5)..(23.45,74.78)--cycle;
\path[fill=pwCrossFill] (34.24,68.2)..controls(33.41,69.46)and(31.72,72.06)..(30.76,74.76)..controls(29.8,77.46)and(29.57,80.27)..(29.26,83.11)..controls(28.96,85.94)and(28.59,88.79)..(28.42,90.23)..controls(28.24,91.67)and(28.27,91.7)..(28.25,91.69)..controls(28.23,91.68)and(28.16,91.64)..(28.99,90.76)..controls(29.83,89.88)and(31.57,88.16)..(32.93,85.74)..controls(34.3,83.32)and(35.29,80.21)..(35.58,76.98)..controls(35.86,73.76)and(35.44,70.42)..(35.24,68.72)..controls(35.04,67.01)and(35.07,66.94)..(34.24,68.2)--cycle;
\path[fill=pwSeq] (72.7,91.96)..controls(75.43,90.38)and(79.36,87.24)..(80.09,84.86)..controls(80.82,82.48)and(78.36,80.86)..(75.52,81.5)..controls(72.68,82.13)and(69.47,85.02)..(67.97,87.42)..controls(66.47,89.81)and(66.69,91.71)..(67.56,92.64)..controls(68.44,93.57)and(69.97,93.54)..(72.7,91.96)--cycle;
\draw[ipeheavier] (13.08,78.1)..controls(17.4,63.17)and(58.45,65.32)..(66.54,68.24);
\draw[ipeheavier] (13,78.39)..controls(25.08,102.1)and(73.08,98.1)..(81.08,78.1);
\node[pwpole] at (13.30,78.28) {};
\node[ipel] at (1,70.38) {$p_{1}$};
\node[ipel] at (84.12,82.53) {$p_{2}$};
\pwdisks{1.8}{62.89/92.33}
\node[ipel] at (13.45,62.74) {${\sf S}_1$};
\node[ipel] at (72.15,91.76) {${\sf S}$};
\pwdisks{1.8}{35.07/66.73,28.41/91.47}
\node[ipel] at (23.4,76.08) {${\sf L}$};
\node[ipel] at (10,87.35) {${\sf D}^*$};
\node[ipel] at (47.78,76.06) {${\sf F}$};
\node[ipel] at (76.28,64.76) {${\sf L}^*$};
\path[fill=pwLateral] (79.2,78.07)..controls(77.55,77.52)and(74.32,76.56)..(72.04,74.92)..controls(69.76,73.27)and(68.44,70.94)..(67.92,69.68)..controls(67.41,68.42)and(67.7,68.23)..(69.06,68.49)..controls(70.42,68.74)and(72.83,69.44)..(74.99,71.25)..controls(77.15,73.06)and(79.06,75.98)..(79.98,77.37)..controls(80.9,78.76)and(80.84,78.62)..(79.2,78.07)--cycle;
\pwdisks{1.8}{66.43/68.28}
\node[pwpole] at (80.95,78.46) {};
\node[ipel] at (189,53.84) {${\sf R}_{1}$};
\path[fill=pwCat] (180.95,61.7)--(188.23,55.62)--(187.65,50.15)--(182.13,51.78)--cycle;
\pwdisks{1.8}{181.17/61.36}
\draw[ipeheavier] (179.13,68.53)--(181,61.41);
\draw[ipeheavier] (165.1,18.42)--(175.82,18.18)--(179.17,28.71);
\draw[ipeheavier] (69.58,18.63)--(83.11,28.62);
\path[fill=pwDoor] (10.27,44.41)..controls(6.65,41.4)and(5.48,37)..(6.9,34.13)..controls(8.31,31.26)and(12.31,29.93)..(14.31,29.26)..controls(16.31,28.59)and(16.31,28.59)..(19.4,30.27)..controls(22.49,31.94)and(28.67,35.29)..(30.29,38.97)..controls(31.9,42.64)and(28.96,46.65)..(24.46,47.84)..controls(19.95,49.04)and(13.89,47.42)..(10.27,44.41)--cycle;
\path[fill=pwZone] (38.11,34.39)..controls(39.52,30.8)and(39.44,25.53)..(39.1,22.31)..controls(38.75,19.09)and(38.14,17.92)..(37.75,17.35)..controls(37.36,16.77)and(37.2,16.79)..(37.58,16.15)..controls(37.97,15.5)and(38.91,14.19)..(43.87,12.62)..controls(48.82,11.04)and(57.79,9.2)..(62.65,9.43)..controls(67.5,9.66)and(68.24,11.97)..(68.53,14.45)..controls(68.83,16.94)and(68.67,19.6)..(68.33,22.15)..controls(67.98,24.69)and(67.46,27.12)..(66.93,29.89)..controls(66.41,32.65)and(65.89,35.76)..(65.54,38.05)..controls(65.19,40.33)and(65.01,41.8)..(64.89,42.67)..controls(64.77,43.53)and(64.71,43.78)..(64.71,44.16)..controls(64.72,44.54)and(64.79,45.06)..(62.3,45.74)..controls(59.82,46.41)and(54.77,47.25)..(49.51,47.2)..controls(44.25,47.14)and(38.78,46.2)..(35.63,45.25)..controls(32.49,44.3)and(31.67,43.34)..(31.26,42.77)..controls(30.86,42.19)and(30.86,41.99)..(32.32,40.93)..controls(33.78,39.88)and(36.69,37.97)..(38.11,34.39)--cycle;
\path[fill=pwSeq] (25.8,25.08)..controls(27.55,24.36)and(28.25,23.91)..(29.97,23.06)..controls(31.69,22.21)and(34.42,20.96)..(35.88,19.21)..controls(37.35,17.46)and(37.54,15.21)..(33.92,15.15)..controls(30.3,15.09)and(22.87,17.22)..(19.65,19.7)..controls(16.43,22.17)and(17.43,24.98)..(19.33,25.89)..controls(21.23,26.8)and(24.04,25.81)..(25.8,25.08)--cycle;
\path[fill=pwCrossFill] (36.58,18.51)..controls(35.75,19.77)and(34.07,22.36)..(33.11,25.07)..controls(32.15,27.77)and(31.91,30.58)..(31.61,33.41)..controls(31.3,36.25)and(30.93,39.1)..(30.76,40.54)..controls(30.59,41.98)and(30.62,42.01)..(30.6,42)..controls(30.57,41.99)and(30.51,41.95)..(31.34,41.06)..controls(32.17,40.18)and(33.91,38.47)..(35.28,36.05)..controls(36.64,33.63)and(37.64,30.52)..(37.92,27.29)..controls(38.21,24.06)and(37.79,20.73)..(37.59,19.03)..controls(37.39,17.32)and(37.41,17.25)..(36.58,18.51)--cycle;
\path[fill=pwSeq] (75.05,42.27)..controls(77.78,40.69)and(81.71,37.55)..(82.44,35.17)..controls(83.17,32.79)and(80.7,31.17)..(77.87,31.81)..controls(75.03,32.44)and(71.81,35.33)..(70.31,37.73)..controls(68.81,40.12)and(69.03,42.02)..(69.91,42.95)..controls(70.78,43.88)and(72.32,43.85)..(75.05,42.27)--cycle;
\draw[ipeheavier] (15.43,28.41)..controls(19.75,13.48)and(60.8,15.63)..(68.89,18.55);
\draw[ipeheavier] (15.34,28.69)..controls(27.43,52.41)and(75.43,48.41)..(83.43,28.41);
\node[pwpole] at (15.65,28.59) {};
\node[ipel] at (3.34,20.69) {$p_{1}$};
\node[ipel] at (86.46,32.84) {$p_{2}$};
\pwdisks{1.8}{65.24/42.64}
\node[ipel] at (15.8,13.05) {${\sf S}_1$};
\node[ipel] at (74.5,42.07) {${\sf S}$};
\pwdisks{1.8}{37.42/17.04,30.75/41.78}
\node[ipel] at (25.75,26.39) {${\sf L}$};
\node[ipel] at (12.34,37.66) {${\sf D}^*$};
\pwdisks{1.8}{68.78/18.59}
\node[ipel] at (50.12,26.37) {${\sf F}$};
\node[pwpole] at (83.30,28.77) {};
\node[ipel] at (78.58,3.89) {${\sf R}_{1}$};
\path[fill=pwCat] (70.53,11.75)--(77.81,5.67)--(77.23,0.2)--(71.71,1.83)--cycle;
\pwdisks{1.8}{70.75/11.4}
\path[fill=pwDoor] (106.27,44.41)..controls(102.65,41.4)and(101.48,37)..(102.9,34.13)..controls(104.31,31.26)and(108.31,29.93)..(110.31,29.26)..controls(112.31,28.59)and(112.31,28.59)..(115.4,30.27)..controls(118.49,31.94)and(124.67,35.29)..(126.29,38.97)..controls(127.9,42.64)and(124.96,46.65)..(120.46,47.84)..controls(115.95,49.04)and(109.89,47.42)..(106.27,44.41)--cycle;
\path[fill=pwZone] (134.11,34.39)..controls(135.52,30.8)and(135.44,25.53)..(135.1,22.31)..controls(134.75,19.09)and(134.14,17.92)..(133.75,17.35)..controls(133.36,16.77)and(133.19,16.79)..(133.58,16.15)..controls(133.97,15.5)and(134.91,14.19)..(139.87,12.62)..controls(144.82,11.04)and(153.79,9.2)..(158.65,9.43)..controls(163.5,9.66)and(164.24,11.97)..(164.53,14.45)..controls(164.83,16.94)and(164.67,19.6)..(164.33,22.15)..controls(163.98,24.69)and(163.46,27.12)..(162.93,29.89)..controls(162.41,32.65)and(161.89,35.76)..(161.54,38.05)..controls(161.19,40.33)and(161.01,41.8)..(160.89,42.67)..controls(160.77,43.53)and(160.71,43.78)..(160.71,44.16)..controls(160.72,44.54)and(160.79,45.06)..(158.3,45.74)..controls(155.81,46.41)and(150.77,47.25)..(145.51,47.2)..controls(140.25,47.14)and(134.78,46.2)..(131.63,45.25)..controls(128.49,44.3)and(127.67,43.34)..(127.26,42.77)..controls(126.86,42.19)and(126.86,41.99)..(128.32,40.93)..controls(129.78,39.88)and(132.69,37.97)..(134.11,34.39)--cycle;
\path[fill=pwSeq] (121.8,25.08)..controls(123.55,24.36)and(124.25,23.91)..(125.97,23.06)..controls(127.69,22.21)and(130.42,20.96)..(131.88,19.21)..controls(133.35,17.46)and(133.54,15.21)..(129.92,15.15)..controls(126.3,15.09)and(118.87,17.22)..(115.65,19.7)..controls(112.43,22.17)and(113.43,24.98)..(115.33,25.89)..controls(117.23,26.8)and(120.04,25.81)..(121.8,25.08)--cycle;
\path[fill=pwCrossFill] (132.58,18.51)..controls(131.75,19.77)and(130.07,22.36)..(129.11,25.07)..controls(128.15,27.77)and(127.91,30.58)..(127.61,33.41)..controls(127.3,36.25)and(126.93,39.1)..(126.76,40.54)..controls(126.59,41.98)and(126.62,42.01)..(126.6,42)..controls(126.57,41.99)and(126.51,41.95)..(127.34,41.06)..controls(128.17,40.18)and(129.91,38.47)..(131.28,36.05)..controls(132.64,33.63)and(133.64,30.52)..(133.92,27.29)..controls(134.21,24.06)and(133.79,20.73)..(133.59,19.03)..controls(133.39,17.32)and(133.41,17.25)..(132.58,18.51)--cycle;
\path[fill=pwSeq] (171.05,42.27)..controls(173.78,40.69)and(177.71,37.55)..(178.44,35.17)..controls(179.17,32.79)and(176.7,31.17)..(173.87,31.81)..controls(171.03,32.44)and(167.81,35.33)..(166.31,37.73)..controls(164.81,40.12)and(165.03,42.02)..(165.91,42.95)..controls(166.78,43.88)and(168.32,43.85)..(171.05,42.27)--cycle;
\draw[ipeheavier] (111.43,28.41)..controls(115.75,13.48)and(156.8,15.63)..(164.89,18.55);
\draw[ipeheavier] (111.34,28.69)..controls(123.43,52.41)and(171.43,48.41)..(179.43,28.41);
\node[pwpole] at (111.65,28.59) {};
\node[ipel] at (99.34,20.69) {$p_{1}$};
\node[ipel] at (182.46,32.84) {$p_{2}$};
\pwdisks{1.8}{161.24/42.64}
\node[ipel] at (111.8,13.05) {${\sf S}_1$};
\node[ipel] at (170.5,42.07) {${\sf S}$};
\pwdisks{1.8}{133.42/17.04,126.75/41.78}
\node[ipel] at (121.75,26.39) {${\sf L}$};
\node[ipel] at (108.35,37.66) {${\sf D}^*$};
\pwdisks{1.8}{164.78/18.59}
\node[ipel] at (146.12,26.37) {${\sf F}$};
\node[pwpole] at (179.30,28.77) {};
\node[ipel] at (174.58,3.89) {${\sf R}_{1}$};
\path[fill=pwCat] (166.53,11.75)--(173.81,5.67)--(173.23,0.2)--(167.71,1.83)--cycle;
\pwdisks{1.8}{166.75/11.4}
\draw[ipeheavier] (68.71,18.58)--(70.58,11.46);
\draw[ipeheavier] (164.82,18.3)--(166.48,11.74);
\pwdisks{1.8}{175.91/18.08}
\node[ipel] at (178.91,11.58) {$x$};}
\pwdeffig{IB32a}{%
\useasboundingbox (0,0) rectangle (112.66,53.94);
\path[fill=pwLock] (49.69,40.12)..controls(47.08,45.59)and(47.48,48.07)..(48.48,49.19)..controls(49.48,50.31)and(51.07,50.07)..(51.97,48.64)..controls(52.87,47.21)and(53.07,44.58)..(49.95,40.52);
\path[fill=pwSeq] (53.94,43.49)..controls(54.97,44.01)and(56.9,44.65)..(58.12,44.23)..controls(59.33,43.81)and(59.82,42.33)..(59.72,40.86)..controls(59.62,39.39)and(58.94,37.93)..(58.05,37.3)..controls(57.16,36.68)and(56.07,36.88)..(55.22,36.81)..controls(54.37,36.74)and(53.76,36.41)..(53.39,37.26)..controls(53.01,38.11)and(52.85,40.13)..(52.83,41.35)..controls(52.81,42.56)and(52.92,42.96)..(53.94,43.49)--cycle;
\path[fill=pwPencilFill] (36.87,28.39)..controls(39.93,30.15)and(42.07,32.01)..(42.68,33.86)..controls(43.28,35.72)and(42.35,37.56)..(42.44,38.79)..controls(42.53,40.02)and(43.64,40.63)..(44.95,40.91)..controls(46.26,41.19)and(47.77,41.13)..(49.02,39.84)..controls(50.27,38.55)and(51.26,36.03)..(50.59,33.3)..controls(49.92,30.57)and(47.6,27.64)..(43.18,25.96)..controls(38.76,24.27)and(32.25,23.85)..(29.01,23.62)..controls(25.76,23.4)and(25.78,23.38)..(27.79,24.19)..controls(29.8,25)and(33.8,26.64)..(36.87,28.39)--cycle;
\path[fill=pwSeq] (36.18,39.82)..controls(37.41,40.3)and(37.96,40.17)..(39.05,38.96)..controls(40.13,37.76)and(41.76,35.49)..(41.55,33.7)..controls(41.33,31.91)and(39.27,30.6)..(37.22,31.26)..controls(35.18,31.91)and(33.16,34.54)..(33.11,36.4)..controls(33.05,38.25)and(34.95,39.34)..(36.18,39.82)--cycle;
\path[fill=pwDoor] (92.31,22.13)..controls(90.1,20.87)and(86.43,18.15)..(84.61,16.64)..controls(82.79,15.14)and(82.82,14.86)..(83.41,12.93)..controls(84,11)and(85.16,7.42)..(89.59,6.84)..controls(94.03,6.26)and(101.75,8.67)..(103.38,11.86)..controls(105,15.05)and(100.53,19.02)..(97.92,21.1)..controls(95.3,23.19)and(94.53,23.39)..(92.31,22.13)--cycle;
\path[fill=pwSeq] (71.84,15.7)..controls(73.92,16.39)and(77.19,17.37)..(79.11,16.42)..controls(81.04,15.47)and(81.61,12.59)..(79.47,10.6)..controls(77.33,8.62)and(72.47,7.53)..(70.1,8.28)..controls(67.73,9.03)and(67.86,11.62)..(68.36,13.12)..controls(68.87,14.61)and(69.76,15.02)..(71.84,15.7)--cycle;
\path[fill=pwDoor] (19.02,38.63)..controls(16.73,36.06)and(15.56,31.65)..(16.98,28.79)..controls(18.39,25.92)and(22.39,24.58)..(24.39,23.92)..controls(26.39,23.25)and(26.39,23.25)..(27.84,24.14)..controls(29.3,25.03)and(32.2,26.81)..(32.49,30.05)..controls(32.77,33.29)and(30.43,38)..(27.56,39.98)..controls(24.69,41.96)and(21.3,41.21)..(19.02,38.63)--cycle;
\path[fill=pwZone] (59.85,36.89)..controls(59.04,34.03)and(57.39,28.38)..(55.52,24.26)..controls(53.65,20.13)and(51.55,17.52)..(50.19,15.64)..controls(48.83,13.75)and(48.22,12.58)..(47.83,12)..controls(47.44,11.43)and(47.27,11.45)..(47.66,10.8)..controls(48.05,10.16)and(48.99,8.85)..(51.63,8.32)..controls(54.27,7.79)and(58.61,8.03)..(61.06,8.69)..controls(63.51,9.34)and(64.07,10.4)..(64.65,11.43)..controls(65.23,12.47)and(65.82,13.49)..(66.64,15.82)..controls(67.47,18.14)and(68.51,21.78)..(70.02,24.95)..controls(71.52,28.12)and(73.48,30.82)..(74.38,32.9)..controls(75.27,34.99)and(75.09,36.46)..(74.97,37.32)..controls(74.84,38.18)and(74.79,38.43)..(74.8,38.88)..controls(74.81,39.32)and(74.9,39.96)..(72.95,40.71)..controls(70.99,41.47)and(66.99,42.34)..(64.6,42.22)..controls(62.2,42.11)and(61.39,41.01)..(61.01,40.42)..controls(60.63,39.83)and(60.66,39.75)..(59.85,36.89)--cycle;
\path[fill=pwSeq] (35.87,19.74)..controls(37.63,19.02)and(38.33,18.57)..(40.05,17.72)..controls(41.76,16.87)and(44.5,15.62)..(45.96,13.87)..controls(47.42,12.12)and(47.62,9.86)..(44,9.8)..controls(40.38,9.74)and(32.95,11.88)..(29.73,14.35)..controls(26.51,16.83)and(27.5,19.64)..(29.41,20.55)..controls(31.31,21.46)and(34.12,20.47)..(35.87,19.74)--cycle;
\path[fill=pwCrossFill] (47.33,13.61)..controls(47.17,15.32)and(46.82,18.8)..(47.66,21.81)..controls(48.49,24.82)and(50.52,27.36)..(52.97,30.29)..controls(55.42,33.23)and(58.3,36.57)..(59.65,38.19)..controls(61.01,39.82)and(60.85,39.72)..(60.86,39.7)..controls(60.86,39.68)and(61.03,39.74)..(60.05,37.73)..controls(59.06,35.71)and(56.92,31.62)..(54.99,28.32)..controls(53.06,25.01)and(51.35,22.47)..(50.13,19.89)..controls(48.9,17.31)and(48.17,14.68)..(47.82,13.33)..controls(47.47,11.98)and(47.49,11.91)..(47.33,13.61)--cycle;
\path[fill=pwSeq] (85.13,36.93)..controls(87.86,35.34)and(91.78,32.21)..(92.52,29.83)..controls(93.25,27.45)and(90.78,25.83)..(87.94,26.46)..controls(85.1,27.1)and(81.89,29.99)..(80.39,32.38)..controls(78.89,34.78)and(79.11,36.67)..(79.99,37.61)..controls(80.86,38.54)and(82.4,38.51)..(85.13,36.93)--cycle;
\draw[ipeheavier] (25.5,23.07)..controls(29.5,7.07)and(89.5,7.07)..(93.5,23.07);
\draw[ipeheavier] (25.42,23.35)..controls(37.5,47.07)and(85.5,43.07)..(93.5,23.07);
\node[pwpole] at (25.73,23.25) {};
\node[pwpole] at (93.38,23.43) {};
\node[ipel] at (13.42,15.35) {$p_{1}$};
\node[ipel] at (96.54,27.5) {$p_{2}$};
\pwdisks{1.8}{75.32/37.3}
\node[ipel] at (25.88,7.71) {${\sf S}_1$};
\node[ipel] at (84.57,36.73) {${\sf S}$};
\pwdisks{1.8}{47.5/11.7,64.67/11.26}
\node[ipel] at (77.36,2.08) {${\sf S}$};
\pwdisks{1.8}{83.41/14.64}
\node[ipel] at (89.41,9.61) {${\sf D}^*$};
\pwdisks{1.8}{60.77/39.57}
\node[ipel] at (60.33,22.19) {${\sf F}$};
\node[ipel] at (18.57,28.95) {${\sf D}^*$};
\pwdisks{1.8}{32.17/31.66}
\node[ipel] at (30.63,39.94) {${\sf S}$};
\node[ipel] at (41.2,18.02) {${\sf L}$};
\pwdisks{1.8}{42.65/37.12}
\node[ipel] at (43.04,28.83) {${\sf P}$};
\pwdisks{1.8}{50.27/38.98}
\node[ipel] at (40.42,43.06) {${\sf H}$};
\node[ipel] at (53.91,46.02) {${\sf S}_1$};}
\pwdeffig{IB32b}{%
\useasboundingbox (0,0) rectangle (112.85,50.19);
\path[fill=pwLock] (61.4,38.62)..controls(56.86,44.79)and(58.22,47.2)..(59.91,48.09)..controls(61.6,48.98)and(63.63,48.35)..(64.11,46.96)..controls(64.59,45.57)and(63.51,43.42)..(61.66,39.02);
\path[fill=pwPencilFill] (37.7,26.29)..controls(40.77,28.04)and(42.91,29.91)..(43.51,31.76)..controls(44.12,33.61)and(43.19,35.46)..(44.04,36.88)..controls(44.89,38.31)and(47.52,39.32)..(50.57,39.75)..controls(53.62,40.18)and(57.1,40.02)..(59.06,39.56)..controls(61.02,39.1)and(61.46,38.33)..(59.05,35.45)..controls(56.64,32.57)and(51.37,27.59)..(45.48,24.88)..controls(39.6,22.17)and(33.09,21.75)..(29.84,21.52)..controls(26.6,21.3)and(26.62,21.28)..(28.63,22.09)..controls(30.64,22.9)and(34.63,24.54)..(37.7,26.29)--cycle;
\path[fill=pwSeq] (37.02,37.71)..controls(38.25,38.19)and(38.79,38.06)..(39.88,36.86)..controls(40.97,35.66)and(42.6,33.39)..(42.39,31.6)..controls(42.17,29.81)and(40.1,28.5)..(38.06,29.15)..controls(36.02,29.81)and(34,32.44)..(33.95,34.29)..controls(33.89,36.15)and(35.79,37.24)..(37.02,37.71)--cycle;
\path[fill=pwDoor] (93.15,20.03)..controls(90.93,18.76)and(87.27,16.04)..(85.45,14.54)..controls(83.63,13.04)and(83.66,12.76)..(84.25,10.83)..controls(84.84,8.9)and(85.99,5.32)..(90.43,4.74)..controls(94.87,4.16)and(102.59,6.57)..(104.21,9.76)..controls(105.84,12.95)and(101.37,16.92)..(98.75,19)..controls(96.14,21.08)and(95.37,21.29)..(93.15,20.03)--cycle;
\path[fill=pwSeq] (72.68,13.6)..controls(74.76,14.29)and(78.03,15.27)..(79.95,14.31)..controls(81.87,13.36)and(82.45,10.48)..(80.31,8.5)..controls(78.17,6.52)and(73.3,5.43)..(70.94,6.18)..controls(68.57,6.93)and(68.69,9.52)..(69.2,11.02)..controls(69.71,12.51)and(70.6,12.91)..(72.68,13.6)--cycle;
\path[fill=pwDoor] (19.85,36.53)..controls(17.57,33.96)and(16.4,29.55)..(17.81,26.68)..controls(19.23,23.82)and(23.23,22.48)..(25.23,21.82)..controls(27.23,21.15)and(27.23,21.15)..(28.68,22.04)..controls(30.14,22.93)and(33.04,24.7)..(33.32,27.95)..controls(33.61,31.19)and(31.27,35.9)..(28.4,37.88)..controls(25.53,39.86)and(22.14,39.11)..(19.85,36.53)--cycle;
\path[fill=pwZone] (60.69,34.79)..controls(59.88,31.93)and(58.23,26.28)..(56.36,22.16)..controls(54.48,18.03)and(52.38,15.42)..(51.03,13.53)..controls(49.67,11.65)and(49.06,10.48)..(48.67,9.9)..controls(48.28,9.33)and(48.11,9.35)..(48.5,8.7)..controls(48.89,8.06)and(49.83,6.75)..(52.47,6.22)..controls(55.11,5.69)and(59.45,5.93)..(61.9,6.58)..controls(64.34,7.24)and(64.91,8.29)..(65.49,9.33)..controls(66.07,10.37)and(66.66,11.39)..(67.48,13.72)..controls(68.3,16.04)and(69.35,19.68)..(70.85,22.85)..controls(72.36,26.01)and(74.32,28.72)..(75.21,30.8)..controls(76.1,32.89)and(75.92,34.36)..(75.8,35.22)..controls(75.68,36.08)and(75.62,36.33)..(75.64,36.78)..controls(75.65,37.22)and(75.74,37.86)..(73.79,38.61)..controls(71.83,39.37)and(67.83,40.24)..(65.43,40.12)..controls(63.03,40.01)and(62.23,38.9)..(61.85,38.32)..controls(61.46,37.73)and(61.5,37.65)..(60.69,34.79)--cycle;
\path[fill=pwSeq] (36.71,17.64)..controls(38.47,16.92)and(39.17,16.46)..(40.89,15.61)..controls(42.6,14.77)and(45.34,13.52)..(46.8,11.77)..controls(48.26,10.02)and(48.46,7.76)..(44.84,7.7)..controls(41.22,7.64)and(33.79,9.78)..(30.57,12.25)..controls(27.35,14.73)and(28.34,17.54)..(30.24,18.45)..controls(32.15,19.36)and(34.96,18.36)..(36.71,17.64)--cycle;
\path[fill=pwCrossFill] (48.17,11.51)..controls(48,13.22)and(47.66,16.7)..(48.49,19.71)..controls(49.33,22.72)and(51.36,25.25)..(53.81,28.19)..controls(56.26,31.13)and(59.13,34.47)..(60.49,36.09)..controls(61.85,37.71)and(61.69,37.62)..(61.7,37.6)..controls(61.7,37.58)and(61.87,37.64)..(60.89,35.62)..controls(59.9,33.61)and(57.76,29.52)..(55.83,26.21)..controls(53.9,22.9)and(52.19,20.37)..(50.96,17.79)..controls(49.74,15.21)and(49.01,12.58)..(48.66,11.23)..controls(48.3,9.88)and(48.33,9.81)..(48.17,11.51)--cycle;
\path[fill=pwSeq] (85.97,34.83)..controls(88.7,33.24)and(92.62,30.1)..(93.35,27.73)..controls(94.08,25.35)and(91.62,23.73)..(88.78,24.36)..controls(85.94,25)and(82.73,27.89)..(81.23,30.28)..controls(79.73,32.68)and(79.95,34.57)..(80.82,35.51)..controls(81.7,36.44)and(83.24,36.41)..(85.97,34.83)--cycle;
\draw[ipeheavier] (26.34,20.97)..controls(30.34,4.97)and(90.34,4.97)..(94.34,20.97);
\draw[ipeheavier] (26.26,21.25)..controls(38.34,44.97)and(86.34,40.97)..(94.34,20.97);
\node[pwpole] at (26.56,21.14) {};
\node[pwpole] at (94.22,21.33) {};
\node[ipel] at (14.26,13.25) {$p_{1}$};
\node[ipel] at (97.38,25.4) {$p_{2}$};
\pwdisks{1.8}{76.15/35.19}
\node[ipel] at (26.72,5.61) {${\sf S}_1$};
\node[ipel] at (85.41,34.63) {${\sf S}$};
\pwdisks{1.8}{48.33/9.6,65.5/9.16,84.25/12.54}
\node[ipel] at (90.25,7.51) {${\sf D}^*$};
\pwdisks{1.8}{61.61/37.47}
\node[ipel] at (61.17,20.09) {${\sf F}$};
\node[ipel] at (19.41,26.85) {${\sf D}^*$};
\pwdisks{1.8}{33.01/29.56}
\node[ipel] at (31.47,37.84) {${\sf S}$};
\node[ipel] at (42.04,15.92) {${\sf L}$};
\pwdisks{1.8}{43.49/35.02}
\node[ipel] at (46.27,27.96) {${\sf P}$};
\node[ipel] at (65.45,42.28) {${\sf H}$};
\node[ipel] at (79.61,1.35) {${\sf S}$};}
\pwdeffig{IB32c}{%
\useasboundingbox (0,0) rectangle (249.67,125.46);
\path[fill=pwLock] (48.63,110.35)..controls(44.09,116.51)and(45.45,118.92)..(47.14,119.81)..controls(48.83,120.7)and(50.86,120.07)..(51.34,118.69)..controls(51.82,117.3)and(50.74,115.15)..(48.89,110.74);
\path[fill=pwSeq] (33.73,109.11)..controls(34.96,109.59)and(35.51,109.46)..(36.6,108.26)..controls(37.68,107.06)and(39.32,104.79)..(39.1,103)..controls(38.88,101.21)and(36.82,99.9)..(34.78,100.55)..controls(32.73,101.21)and(30.71,103.84)..(30.66,105.69)..controls(30.6,107.55)and(32.51,108.64)..(33.73,109.11)--cycle;
\path[fill=pwSeq] (54.03,113.3)..controls(55.34,113.67)and(57.27,114.16)..(58.43,113.57)..controls(59.59,112.98)and(59.98,111.31)..(59.67,109.96)..controls(59.36,108.62)and(58.36,107.59)..(57.26,106.95)..controls(56.16,106.31)and(54.95,106.04)..(53.95,106.02)..controls(52.95,106)and(52.16,106.23)..(51.76,107.33)..controls(51.37,108.43)and(51.36,110.41)..(51.7,111.53)..controls(52.04,112.66)and(52.72,112.92)..(54.03,113.3)--cycle;
\path[fill=pwPencilFill] (36.06,98.6)..controls(38.83,100.36)and(40.38,102.24)..(40.61,104.11)..controls(40.83,105.98)and(39.73,107.84)..(40.12,109.06)..controls(40.5,110.28)and(42.37,110.86)..(43.9,111.32)..controls(45.42,111.77)and(46.61,112.11)..(47.72,110.73)..controls(48.84,109.34)and(49.88,106.23)..(49.38,103.3)..controls(48.87,100.37)and(46.81,97.63)..(42.53,96.05)..controls(38.24,94.47)and(31.73,94.04)..(28.49,93.82)..controls(25.24,93.59)and(25.26,93.57)..(27.27,94.38)..controls(29.28,95.19)and(33.28,96.83)..(36.06,98.6)--cycle;
\path[fill=pwDoor] (18.38,109.1)..controls(16.22,106.25)and(15.04,101.85)..(16.46,98.98)..controls(17.87,96.11)and(21.87,94.78)..(23.87,94.11)..controls(25.87,93.44)and(25.87,93.44)..(27.06,94.13)..controls(28.25,94.82)and(30.63,96.2)..(30.8,99.72)..controls(30.96,103.24)and(28.92,108.9)..(26.31,111.08)..controls(23.71,113.26)and(20.55,111.96)..(18.38,109.1)--cycle;
\path[fill=pwZone] (59.33,107.09)..controls(58.52,104.22)and(56.88,98.58)..(55,94.45)..controls(53.13,90.32)and(51.03,87.72)..(49.67,85.83)..controls(48.32,83.94)and(47.7,82.77)..(47.31,82.2)..controls(46.92,81.62)and(46.76,81.64)..(47.15,81)..controls(47.53,80.35)and(48.48,79.04)..(55.05,78.12)..controls(61.63,77.2)and(73.84,76.67)..(79.32,77.71)..controls(84.8,78.76)and(83.53,81.38)..(82.25,83.13)..controls(80.97,84.88)and(79.66,85.77)..(78.54,87.85)..controls(77.41,89.94)and(76.46,93.22)..(75.88,96.06)..controls(75.31,98.91)and(75.12,101.31)..(74.94,103.25)..controls(74.75,105.18)and(74.57,106.65)..(74.45,107.51)..controls(74.33,108.38)and(74.27,108.63)..(74.28,109.07)..controls(74.3,109.51)and(74.39,110.15)..(72.43,110.91)..controls(70.48,111.66)and(66.48,112.53)..(64.08,112.42)..controls(61.68,112.3)and(60.88,111.2)..(60.49,110.61)..controls(60.11,110.02)and(60.14,109.95)..(59.33,107.09)--cycle;
\path[fill=pwSeq] (35.36,89.93)..controls(37.11,89.21)and(37.81,88.76)..(39.53,87.91)..controls(41.25,87.06)and(43.98,85.81)..(45.44,84.06)..controls(46.91,82.31)and(47.1,80.06)..(43.48,80)..controls(39.86,79.94)and(32.43,82.07)..(29.21,84.55)..controls(25.99,87.02)and(26.99,89.83)..(28.89,90.74)..controls(30.79,91.65)and(33.6,90.66)..(35.36,89.93)--cycle;
\path[fill=pwCrossFill] (46.81,83.81)..controls(46.65,85.51)and(46.3,89)..(47.14,92)..controls(47.98,95.01)and(50,97.55)..(52.45,100.48)..controls(54.9,103.42)and(57.78,106.76)..(59.14,108.38)..controls(60.5,110.01)and(60.33,109.91)..(60.34,109.89)..controls(60.35,109.88)and(60.52,109.93)..(59.53,107.92)..controls(58.55,105.9)and(56.4,101.82)..(54.48,98.51)..controls(52.55,95.2)and(50.83,92.67)..(49.61,90.09)..controls(48.39,87.5)and(47.66,84.87)..(47.3,83.52)..controls(46.95,82.17)and(46.97,82.1)..(46.81,83.81)--cycle;
\path[fill=pwSeq] (84.61,107.12)..controls(87.34,105.54)and(91.27,102.4)..(92,100.02)..controls(92.73,97.64)and(90.27,96.02)..(87.43,96.66)..controls(84.59,97.29)and(81.37,100.18)..(79.87,102.58)..controls(78.38,104.97)and(78.59,106.87)..(79.47,107.8)..controls(80.35,108.73)and(81.88,108.7)..(84.61,107.12)--cycle;
\draw[ipeheavier] (24.99,93.26)..controls(29.92,79.38)and(64.75,79.05)..(81.04,84.2);
\draw[ipeheavier] (24.91,93.54)..controls(36.99,117.26)and(84.99,113.26)..(92.99,93.26);
\node[pwpole] at (25.21,93.44) {};
\node[ipel] at (12.91,85.54) {$p_{1}$};
\node[ipel] at (96.02,97.69) {$p_{2}$};
\pwdisks{1.8}{74.8/107.49}
\node[ipel] at (25.36,77.9) {${\sf S}_1$};
\node[ipel] at (84.06,106.92) {${\sf S}$};
\pwdisks{1.8}{46.98/81.89,60.26/109.77}
\node[ipel] at (18.06,99.14) {${\sf D}^*$};
\node[ipel] at (30.12,110.13) {${\sf S}$};
\node[ipel] at (40.68,88.21) {${\sf L}$};
\node[ipel] at (42.52,99.02) {${\sf P}$};
\pwdisks{1.8}{30.47/100.64,40.26/106.53,49.04/108.98}
\node[ipel] at (53.51,114.74) {${\sf S}_1$};
\node[ipel] at (38.63,114.39) {${\sf H}$};
\path[fill=pwLateral] (92.14,93.63)..controls(90.49,93.08)and(87.26,92.13)..(84.98,90.48)..controls(82.7,88.84)and(81.38,86.5)..(80.86,85.24)..controls(80.35,83.98)and(80.65,83.79)..(82,84.05)..controls(83.36,84.31)and(85.77,85)..(87.93,86.81)..controls(90.09,88.62)and(92,91.54)..(92.92,92.93)..controls(93.84,94.32)and(93.78,94.18)..(92.14,93.63)--cycle;
\node[pwpole] at (92.86,93.62) {};
\pwdisks{1.8}{81.25/84.44}
\node[ipel] at (89.22,80.32) {${\sf L}^*$};
\node[ipel] at (64.47,89.76) {${\sf F}$};
\draw[ipeheavier] (81.07,20.44)--(93,29.59);
\draw[ipeheavier] (193.11,20.48)--(203.04,20.21)--(204.82,29.88);
\path[fill=pwZone] (59.85,41.91)..controls(59.05,39.05)and(57.4,33.4)..(55.52,29.27)..controls(53.65,25.15)and(51.55,22.54)..(50.19,20.65)..controls(48.84,18.76)and(48.22,17.6)..(47.83,17.02)..controls(47.44,16.45)and(47.28,16.46)..(47.67,15.82)..controls(48.06,15.18)and(49,13.87)..(54.59,13.23)..controls(60.18,12.59)and(70.43,12.62)..(76.18,13.58)..controls(81.93,14.54)and(83.19,16.41)..(82.89,17.88)..controls(82.59,19.35)and(80.74,20.42)..(79.33,22.59)..controls(77.93,24.76)and(76.98,28.04)..(76.4,30.89)..controls(75.83,33.73)and(75.64,36.13)..(75.46,38.07)..controls(75.27,40.01)and(75.09,41.48)..(74.97,42.34)..controls(74.85,43.2)and(74.79,43.45)..(74.8,43.89)..controls(74.82,44.34)and(74.91,44.97)..(72.95,45.73)..controls(71,46.48)and(67,47.36)..(64.6,47.24)..controls(62.2,47.13)and(61.4,46.02)..(61.01,45.43)..controls(60.63,44.85)and(60.66,44.77)..(59.85,41.91)--cycle;
\path[fill=pwLock] (48.63,46.35)..controls(44.09,52.51)and(45.45,54.92)..(47.14,55.81)..controls(48.83,56.7)and(50.86,56.07)..(51.34,54.69)..controls(51.82,53.3)and(50.74,51.15)..(48.89,46.74);
\path[fill=pwSeq] (33.73,45.11)..controls(34.96,45.59)and(35.51,45.46)..(36.59,44.26)..controls(37.68,43.06)and(39.31,40.79)..(39.1,39)..controls(38.88,37.21)and(36.82,35.9)..(34.77,36.55)..controls(32.73,37.21)and(30.71,39.84)..(30.66,41.69)..controls(30.6,43.55)and(32.5,44.64)..(33.73,45.11)--cycle;
\path[fill=pwSeq] (54.03,49.3)..controls(55.34,49.67)and(57.27,50.16)..(58.43,49.57)..controls(59.59,48.98)and(59.98,47.31)..(59.67,45.96)..controls(59.36,44.62)and(58.36,43.59)..(57.26,42.95)..controls(56.16,42.31)and(54.95,42.04)..(53.95,42.02)..controls(52.95,42)and(52.16,42.23)..(51.76,43.33)..controls(51.37,44.43)and(51.36,46.41)..(51.7,47.53)..controls(52.04,48.66)and(52.72,48.92)..(54.03,49.3)--cycle;
\path[fill=pwPencilFill] (36.06,34.6)..controls(38.83,36.36)and(40.38,38.24)..(40.61,40.11)..controls(40.83,41.98)and(39.73,43.84)..(40.12,45.06)..controls(40.5,46.28)and(42.37,46.86)..(43.9,47.32)..controls(45.42,47.77)and(46.61,48.11)..(47.72,46.73)..controls(48.84,45.34)and(49.88,42.23)..(49.38,39.3)..controls(48.87,36.37)and(46.81,33.63)..(42.53,32.05)..controls(38.24,30.47)and(31.73,30.04)..(28.49,29.82)..controls(25.24,29.59)and(25.26,29.57)..(27.27,30.38)..controls(29.28,31.19)and(33.28,32.83)..(36.06,34.6)--cycle;
\path[fill=pwDoor] (18.38,45.1)..controls(16.22,42.25)and(15.04,37.85)..(16.46,34.98)..controls(17.87,32.11)and(21.87,30.78)..(23.87,30.11)..controls(25.87,29.44)and(25.87,29.44)..(27.06,30.13)..controls(28.25,30.82)and(30.63,32.2)..(30.8,35.72)..controls(30.96,39.24)and(28.92,44.9)..(26.31,47.08)..controls(23.71,49.26)and(20.55,47.96)..(18.38,45.1)--cycle;
\path[fill=pwSeq] (35.36,25.93)..controls(37.11,25.21)and(37.81,24.76)..(39.53,23.91)..controls(41.25,23.06)and(43.98,21.81)..(45.44,20.06)..controls(46.91,18.31)and(47.1,16.06)..(43.48,16)..controls(39.86,15.94)and(32.43,18.07)..(29.21,20.55)..controls(25.99,23.02)and(26.99,25.83)..(28.89,26.74)..controls(30.79,27.65)and(33.6,26.66)..(35.36,25.93)--cycle;
\path[fill=pwCrossFill] (46.81,19.81)..controls(46.65,21.51)and(46.3,25)..(47.14,28)..controls(47.98,31.01)and(50,33.55)..(52.45,36.48)..controls(54.9,39.42)and(57.78,42.76)..(59.14,44.38)..controls(60.5,46.01)and(60.33,45.91)..(60.34,45.89)..controls(60.35,45.88)and(60.52,45.93)..(59.53,43.92)..controls(58.55,41.9)and(56.4,37.82)..(54.48,34.51)..controls(52.55,31.2)and(50.83,28.67)..(49.61,26.09)..controls(48.39,23.5)and(47.66,20.87)..(47.3,19.52)..controls(46.95,18.17)and(46.97,18.1)..(46.81,19.81)--cycle;
\path[fill=pwSeq] (84.61,43.12)..controls(87.34,41.54)and(91.27,38.4)..(92,36.02)..controls(92.73,33.64)and(90.27,32.02)..(87.43,32.66)..controls(84.59,33.29)and(81.37,36.18)..(79.87,38.58)..controls(78.38,40.97)and(78.59,42.87)..(79.47,43.8)..controls(80.35,44.73)and(81.88,44.7)..(84.61,43.12)--cycle;
\draw[ipeheavier] (24.99,29.26)..controls(29.92,15.38)and(64.75,15.05)..(81.04,20.2);
\draw[ipeheavier] (24.91,29.54)..controls(36.99,53.26)and(84.99,49.26)..(92.99,29.26);
\node[pwpole] at (25.21,29.44) {};
\node[ipel] at (12.91,21.54) {$p_{1}$};
\node[ipel] at (96.02,33.69) {$p_{2}$};
\pwdisks{1.8}{74.8/43.49}
\node[ipel] at (25.36,13.9) {${\sf S}_1$};
\node[ipel] at (84.06,42.92) {${\sf S}$};
\pwdisks{1.8}{46.98/17.89,60.26/45.77}
\node[ipel] at (18.06,35.14) {${\sf D}^*$};
\node[ipel] at (30.12,46.13) {${\sf S}$};
\node[ipel] at (40.68,24.21) {${\sf L}$};
\node[ipel] at (42.52,35.02) {${\sf P}$};
\pwdisks{1.8}{30.47/36.64,40.26/42.53,49.04/44.98}
\node[ipel] at (53.51,50.74) {${\sf S}_1$};
\node[ipel] at (38.63,50.39) {${\sf H}$};
\node[pwpole] at (92.86,29.62) {};
\pwdisks{1.8}{81.25/20.44}
\node[ipel] at (89.18,5.14) {${\sf R}_{1}$};
\node[ipel] at (63.53,25.58) {${\sf F}$};
\path[fill=pwCat] (82.22,11.75)--(89.5,5.67)--(88.92,0.2)--(83.4,1.83)--cycle;
\pwdisks{1.8}{82.52/11.71}
\path[fill=pwZone] (171.85,41.91)..controls(171.05,39.05)and(169.4,33.4)..(167.52,29.27)..controls(165.65,25.15)and(163.55,22.54)..(162.19,20.65)..controls(160.84,18.76)and(160.22,17.6)..(159.83,17.02)..controls(159.44,16.45)and(159.28,16.46)..(159.67,15.82)..controls(160.06,15.18)and(161,13.87)..(166.59,13.23)..controls(172.18,12.59)and(182.43,12.62)..(188.18,13.58)..controls(193.93,14.54)and(195.19,16.41)..(194.89,17.88)..controls(194.59,19.35)and(192.74,20.42)..(191.33,22.59)..controls(189.93,24.76)and(188.98,28.04)..(188.4,30.89)..controls(187.83,33.73)and(187.64,36.13)..(187.46,38.07)..controls(187.27,40.01)and(187.09,41.48)..(186.97,42.34)..controls(186.85,43.2)and(186.79,43.45)..(186.8,43.89)..controls(186.82,44.34)and(186.91,44.97)..(184.95,45.73)..controls(183,46.48)and(179,47.36)..(176.6,47.24)..controls(174.2,47.13)and(173.4,46.02)..(173.01,45.43)..controls(172.63,44.85)and(172.66,44.77)..(171.85,41.91)--cycle;
\path[fill=pwLock] (160.63,46.35)..controls(156.09,52.51)and(157.45,54.92)..(159.14,55.81)..controls(160.83,56.7)and(162.86,56.07)..(163.34,54.69)..controls(163.82,53.3)and(162.74,51.15)..(160.89,46.74);
\path[fill=pwSeq] (145.73,45.11)..controls(146.96,45.59)and(147.51,45.46)..(148.6,44.26)..controls(149.68,43.06)and(151.32,40.79)..(151.1,39)..controls(150.88,37.21)and(148.82,35.9)..(146.78,36.55)..controls(144.73,37.21)and(142.72,39.84)..(142.66,41.69)..controls(142.6,43.55)and(144.51,44.64)..(145.73,45.11)--cycle;
\path[fill=pwSeq] (166.03,49.3)..controls(167.34,49.67)and(169.27,50.16)..(170.43,49.57)..controls(171.59,48.98)and(171.98,47.31)..(171.67,45.96)..controls(171.36,44.62)and(170.36,43.59)..(169.26,42.95)..controls(168.16,42.31)and(166.95,42.04)..(165.95,42.02)..controls(164.95,42)and(164.16,42.23)..(163.76,43.33)..controls(163.37,44.43)and(163.36,46.41)..(163.7,47.53)..controls(164.04,48.66)and(164.72,48.92)..(166.03,49.3)--cycle;
\path[fill=pwPencilFill] (148.06,34.6)..controls(150.83,36.36)and(152.38,38.24)..(152.61,40.11)..controls(152.83,41.98)and(151.73,43.84)..(152.12,45.06)..controls(152.5,46.28)and(154.37,46.86)..(155.9,47.32)..controls(157.42,47.77)and(158.61,48.11)..(159.72,46.73)..controls(160.84,45.34)and(161.88,42.23)..(161.38,39.3)..controls(160.87,36.37)and(158.81,33.63)..(154.53,32.05)..controls(150.24,30.47)and(143.73,30.04)..(140.49,29.82)..controls(137.24,29.59)and(137.26,29.57)..(139.27,30.38)..controls(141.28,31.19)and(145.28,32.83)..(148.06,34.6)--cycle;
\path[fill=pwDoor] (130.38,45.1)..controls(128.22,42.25)and(127.05,37.85)..(128.46,34.98)..controls(129.87,32.11)and(133.87,30.78)..(135.87,30.11)..controls(137.87,29.44)and(137.87,29.44)..(139.06,30.13)..controls(140.25,30.82)and(142.63,32.2)..(142.8,35.72)..controls(142.96,39.24)and(140.92,44.9)..(138.31,47.08)..controls(135.71,49.26)and(132.55,47.96)..(130.38,45.1)--cycle;
\path[fill=pwSeq] (147.36,25.93)..controls(149.11,25.21)and(149.81,24.76)..(151.53,23.91)..controls(153.25,23.06)and(155.98,21.81)..(157.44,20.06)..controls(158.91,18.31)and(159.1,16.06)..(155.48,16)..controls(151.86,15.94)and(144.43,18.07)..(141.21,20.55)..controls(137.99,23.02)and(138.99,25.83)..(140.89,26.74)..controls(142.79,27.65)and(145.6,26.66)..(147.36,25.93)--cycle;
\path[fill=pwCrossFill] (158.81,19.81)..controls(158.65,21.51)and(158.3,25)..(159.14,28)..controls(159.98,31.01)and(162,33.55)..(164.45,36.48)..controls(166.9,39.42)and(169.78,42.76)..(171.14,44.38)..controls(172.5,46.01)and(172.33,45.91)..(172.34,45.89)..controls(172.35,45.88)and(172.52,45.93)..(171.53,43.92)..controls(170.55,41.9)and(168.4,37.82)..(166.48,34.51)..controls(164.55,31.2)and(162.83,28.67)..(161.61,26.09)..controls(160.39,23.5)and(159.66,20.87)..(159.3,19.52)..controls(158.95,18.17)and(158.97,18.1)..(158.81,19.81)--cycle;
\path[fill=pwSeq] (196.61,43.12)..controls(199.34,41.54)and(203.27,38.4)..(204,36.02)..controls(204.73,33.64)and(202.27,32.02)..(199.43,32.66)..controls(196.59,33.29)and(193.37,36.18)..(191.87,38.58)..controls(190.38,40.97)and(190.59,42.87)..(191.47,43.8)..controls(192.35,44.73)and(193.88,44.7)..(196.61,43.12)--cycle;
\draw[ipeheavier] (136.99,29.26)..controls(141.92,15.38)and(176.75,15.05)..(193.04,20.2);
\draw[ipeheavier] (136.91,29.54)..controls(148.99,53.26)and(196.99,49.26)..(204.99,29.26);
\node[pwpole] at (137.21,29.44) {};
\node[ipel] at (124.91,21.54) {$p_{1}$};
\node[ipel] at (208.02,33.69) {$p_{2}$};
\pwdisks{1.8}{186.8/43.49}
\node[ipel] at (137.36,13.9) {${\sf S}_1$};
\node[ipel] at (196.06,42.92) {${\sf S}$};
\pwdisks{1.8}{158.98/17.89,172.26/45.77}
\node[ipel] at (130.06,35.14) {${\sf D}^*$};
\node[ipel] at (142.12,46.13) {${\sf S}$};
\node[ipel] at (152.68,24.21) {${\sf L}$};
\node[ipel] at (154.52,35.02) {${\sf P}$};
\pwdisks{1.8}{142.47/36.64,152.26/42.53,161.04/44.98}
\node[ipel] at (165.51,50.74) {${\sf S}_1$};
\node[ipel] at (150.63,50.39) {${\sf H}$};
\node[pwpole] at (204.86,29.62) {};
\pwdisks{1.8}{193.25/20.44}
\node[ipel] at (201.18,5.14) {${\sf R}_{1}$};
\node[ipel] at (175.53,25.58) {${\sf F}$};
\path[fill=pwCat] (194.22,11.75)--(201.5,5.67)--(200.92,0.2)--(195.4,1.83)--cycle;
\pwdisks{1.8}{194.52/11.71}
\draw[ipeheavier] (81.16,20.46)--(82.41,11.79);
\draw[ipeheavier] (193.29,20.37)--(194.56,11.91);
\pwdisks{1.8}{203.05/20.46}
\path[fill=pwLock] (160.63,110.35)..controls(156.09,116.51)and(157.45,118.92)..(159.14,119.81)..controls(160.83,120.7)and(162.86,120.07)..(163.34,118.69)..controls(163.82,117.3)and(162.74,115.15)..(160.89,110.74);
\path[fill=pwSeq] (145.73,109.11)..controls(146.96,109.59)and(147.51,109.46)..(148.6,108.26)..controls(149.68,107.06)and(151.32,104.79)..(151.1,103)..controls(150.88,101.21)and(148.82,99.9)..(146.78,100.55)..controls(144.73,101.21)and(142.72,103.84)..(142.66,105.69)..controls(142.6,107.55)and(144.51,108.64)..(145.73,109.11)--cycle;
\path[fill=pwSeq] (166.03,113.3)..controls(167.34,113.67)and(169.27,114.16)..(170.43,113.57)..controls(171.59,112.98)and(171.98,111.31)..(171.67,109.96)..controls(171.36,108.62)and(170.36,107.59)..(169.26,106.95)..controls(168.16,106.31)and(166.95,106.04)..(165.95,106.02)..controls(164.95,106)and(164.16,106.23)..(163.76,107.33)..controls(163.37,108.43)and(163.36,110.41)..(163.7,111.53)..controls(164.04,112.66)and(164.72,112.92)..(166.03,113.3)--cycle;
\path[fill=pwPencilFill] (148.06,98.6)..controls(150.83,100.36)and(152.38,102.24)..(152.61,104.11)..controls(152.83,105.98)and(151.73,107.84)..(152.12,109.06)..controls(152.5,110.28)and(154.37,110.86)..(155.9,111.32)..controls(157.42,111.77)and(158.61,112.11)..(159.72,110.73)..controls(160.84,109.34)and(161.88,106.23)..(161.38,103.3)..controls(160.87,100.37)and(158.81,97.63)..(154.53,96.05)..controls(150.24,94.47)and(143.73,94.04)..(140.49,93.82)..controls(137.24,93.59)and(137.26,93.57)..(139.27,94.38)..controls(141.28,95.19)and(145.28,96.83)..(148.06,98.6)--cycle;
\path[fill=pwDoor] (130.38,109.1)..controls(128.22,106.25)and(127.05,101.85)..(128.46,98.98)..controls(129.87,96.11)and(133.87,94.78)..(135.87,94.11)..controls(137.87,93.44)and(137.87,93.44)..(139.06,94.13)..controls(140.25,94.82)and(142.63,96.2)..(142.8,99.72)..controls(142.96,103.24)and(140.92,108.9)..(138.31,111.08)..controls(135.71,113.26)and(132.55,111.96)..(130.38,109.1)--cycle;
\path[fill=pwZone] (171.33,107.09)..controls(170.52,104.22)and(168.88,98.58)..(167,94.45)..controls(165.13,90.32)and(163.03,87.72)..(161.67,85.83)..controls(160.32,83.94)and(159.7,82.77)..(159.31,82.2)..controls(158.92,81.62)and(158.76,81.64)..(159.15,81)..controls(159.53,80.35)and(160.48,79.04)..(167.05,78.12)..controls(173.63,77.2)and(185.84,76.67)..(191.32,77.71)..controls(196.8,78.76)and(195.53,81.38)..(194.25,83.13)..controls(192.97,84.88)and(191.66,85.77)..(190.54,87.85)..controls(189.41,89.94)and(188.46,93.22)..(187.88,96.06)..controls(187.31,98.91)and(187.12,101.31)..(186.94,103.25)..controls(186.75,105.18)and(186.57,106.65)..(186.45,107.51)..controls(186.33,108.38)and(186.27,108.63)..(186.28,109.07)..controls(186.3,109.51)and(186.39,110.15)..(184.43,110.91)..controls(182.48,111.66)and(178.48,112.53)..(176.08,112.42)..controls(173.68,112.3)and(172.88,111.2)..(172.49,110.61)..controls(172.11,110.02)and(172.14,109.95)..(171.33,107.09)--cycle;
\path[fill=pwSeq] (147.36,89.93)..controls(149.11,89.21)and(149.81,88.76)..(151.53,87.91)..controls(153.25,87.06)and(155.98,85.81)..(157.44,84.06)..controls(158.91,82.31)and(159.1,80.06)..(155.48,80)..controls(151.86,79.94)and(144.43,82.07)..(141.21,84.55)..controls(137.99,87.02)and(138.99,89.83)..(140.89,90.74)..controls(142.79,91.65)and(145.6,90.66)..(147.36,89.93)--cycle;
\path[fill=pwCrossFill] (158.81,83.81)..controls(158.65,85.51)and(158.3,89)..(159.14,92)..controls(159.98,95.01)and(162,97.55)..(164.45,100.48)..controls(166.9,103.42)and(169.78,106.76)..(171.14,108.38)..controls(172.5,110.01)and(172.33,109.91)..(172.34,109.89)..controls(172.35,109.88)and(172.52,109.93)..(171.53,107.92)..controls(170.55,105.9)and(168.4,101.82)..(166.48,98.51)..controls(164.55,95.2)and(162.83,92.67)..(161.61,90.09)..controls(160.39,87.5)and(159.66,84.87)..(159.3,83.52)..controls(158.95,82.17)and(158.97,82.1)..(158.81,83.81)--cycle;
\path[fill=pwSeq] (196.61,107.12)..controls(199.34,105.54)and(203.27,102.4)..(204,100.02)..controls(204.73,97.64)and(202.27,96.02)..(199.43,96.66)..controls(196.59,97.29)and(193.37,100.18)..(191.87,102.58)..controls(190.38,104.97)and(190.59,106.87)..(191.47,107.8)..controls(192.35,108.73)and(193.88,108.7)..(196.61,107.12)--cycle;
\draw[ipeheavier] (136.99,93.26)..controls(141.92,79.38)and(176.75,79.05)..(193.04,84.2);
\draw[ipeheavier] (136.91,93.54)..controls(148.99,117.26)and(196.99,113.26)..(204.99,93.26);
\node[pwpole] at (137.21,93.44) {};
\node[ipel] at (124.91,85.54) {$p_{1}$};
\node[ipel] at (208.02,97.69) {$p_{2}$};
\pwdisks{1.8}{186.8/107.49}
\node[ipel] at (137.36,77.9) {${\sf S}_1$};
\node[ipel] at (196.06,106.92) {${\sf S}$};
\pwdisks{1.8}{158.98/81.89,172.26/109.77}
\node[ipel] at (130.06,99.14) {${\sf D}^*$};
\node[ipel] at (142.12,110.13) {${\sf S}$};
\node[ipel] at (152.68,88.21) {${\sf L}$};
\node[ipel] at (154.52,99.02) {${\sf P}$};
\pwdisks{1.8}{142.47/100.64,152.26/106.53,161.04/108.98}
\node[ipel] at (165.51,114.74) {${\sf S}_1$};
\node[ipel] at (150.63,114.39) {${\sf H}$};
\path[fill=pwLateral] (204.14,93.63)..controls(202.49,93.08)and(199.26,92.13)..(196.98,90.48)..controls(194.7,88.84)and(193.38,86.5)..(192.86,85.24)..controls(192.35,83.98)and(192.65,83.79)..(194,84.05)..controls(195.36,84.31)and(197.77,85)..(199.93,86.81)..controls(202.09,88.62)and(204,91.54)..(204.92,92.93)..controls(205.84,94.32)and(205.78,94.18)..(204.14,93.63)--cycle;
\node[pwpole] at (204.86,93.62) {};
\pwdisks{1.8}{193.25/84.44}
\node[ipel] at (201.22,80.32) {${\sf L}^*$};
\node[ipel] at (176.47,89.76) {${\sf F}$};
\node[ipel] at (203.25,68.84) {${\sf R}_{1}$};
\path[fill=pwCat] (196.29,75.45)--(203.57,69.37)--(202.99,63.9)--(197.47,65.54)--cycle;
\pwdisks{1.8}{196.59/75.41}
\draw[ipeheavier] (192.9,84.4)--(196.4,75.56);
\node[ipel] at (206.05,13.96) {$x$};}
\pwdeffig{IB32d}{%
\useasboundingbox (0,0) rectangle (249.67,125.46);
\path[fill=pwLock] (59.86,110.47)..controls(55.33,116.64)and(56.68,119.04)..(58.37,119.93)..controls(60.06,120.83)and(62.09,120.2)..(62.57,118.81)..controls(63.05,117.42)and(61.97,115.27)..(60.12,110.86);
\path[fill=pwPencilFill] (36.17,98.14)..controls(39.24,99.89)and(41.37,101.75)..(41.98,103.61)..controls(42.58,105.46)and(41.65,107.3)..(42.5,108.73)..controls(43.35,110.16)and(45.98,111.17)..(49.03,111.6)..controls(52.09,112.03)and(55.56,111.87)..(57.52,111.41)..controls(59.48,110.95)and(59.92,110.18)..(57.51,107.3)..controls(55.1,104.42)and(49.83,99.43)..(43.95,96.73)..controls(38.06,94.02)and(31.55,93.59)..(28.31,93.37)..controls(25.06,93.15)and(25.08,93.12)..(27.09,93.93)..controls(29.1,94.74)and(33.1,96.39)..(36.17,98.14)--cycle;
\pwdisks{1.8}{41.95/106.86}
\node[ipel] at (44.74,99.81) {${\sf P}$};
\node[ipel] at (63.92,114.12) {${\sf H}$};
\path[fill=pwSeq] (33.73,109.11)..controls(34.96,109.59)and(35.51,109.46)..(36.6,108.26)..controls(37.68,107.06)and(39.32,104.79)..(39.1,103)..controls(38.88,101.21)and(36.82,99.9)..(34.78,100.55)..controls(32.73,101.21)and(30.71,103.84)..(30.66,105.69)..controls(30.6,107.55)and(32.51,108.64)..(33.73,109.11)--cycle;
\path[fill=pwDoor] (18.38,109.1)..controls(16.22,106.25)and(15.04,101.85)..(16.46,98.98)..controls(17.87,96.11)and(21.87,94.78)..(23.87,94.11)..controls(25.87,93.44)and(25.87,93.44)..(27.06,94.13)..controls(28.25,94.82)and(30.63,96.2)..(30.8,99.72)..controls(30.96,103.24)and(28.92,108.9)..(26.31,111.08)..controls(23.71,113.26)and(20.55,111.96)..(18.38,109.1)--cycle;
\path[fill=pwZone] (59.33,107.09)..controls(58.52,104.22)and(56.88,98.58)..(55,94.45)..controls(53.13,90.32)and(51.03,87.72)..(49.67,85.83)..controls(48.32,83.94)and(47.7,82.77)..(47.31,82.2)..controls(46.92,81.62)and(46.76,81.64)..(47.15,81)..controls(47.53,80.35)and(48.48,79.04)..(52.95,78.57)..controls(57.43,78.1)and(65.45,78.47)..(71.61,78.66)..controls(77.77,78.85)and(82.08,78.86)..(83.55,79.72)..controls(85.02,80.58)and(83.65,82.29)..(82.31,83.59)..controls(80.97,84.88)and(79.66,85.77)..(78.54,87.85)..controls(77.41,89.94)and(76.46,93.22)..(75.88,96.06)..controls(75.31,98.91)and(75.12,101.31)..(74.94,103.25)..controls(74.75,105.18)and(74.57,106.65)..(74.45,107.51)..controls(74.33,108.38)and(74.27,108.63)..(74.28,109.07)..controls(74.3,109.51)and(74.39,110.15)..(72.43,110.91)..controls(70.48,111.66)and(66.48,112.53)..(64.08,112.42)..controls(61.68,112.3)and(60.88,111.2)..(60.49,110.61)..controls(60.11,110.02)and(60.14,109.95)..(59.33,107.09)--cycle;
\path[fill=pwSeq] (35.36,89.93)..controls(37.11,89.21)and(37.81,88.76)..(39.53,87.91)..controls(41.25,87.06)and(43.98,85.81)..(45.44,84.06)..controls(46.91,82.31)and(47.1,80.06)..(43.48,80)..controls(39.86,79.94)and(32.43,82.07)..(29.21,84.55)..controls(25.99,87.02)and(26.99,89.83)..(28.89,90.74)..controls(30.79,91.65)and(33.6,90.66)..(35.36,89.93)--cycle;
\path[fill=pwCrossFill] (46.81,83.81)..controls(46.65,85.51)and(46.3,89)..(47.14,92)..controls(47.98,95.01)and(50,97.55)..(52.45,100.48)..controls(54.9,103.42)and(57.78,106.76)..(59.14,108.38)..controls(60.5,110.01)and(60.33,109.91)..(60.34,109.89)..controls(60.35,109.88)and(60.52,109.93)..(59.53,107.92)..controls(58.55,105.9)and(56.4,101.82)..(54.48,98.51)..controls(52.55,95.2)and(50.83,92.67)..(49.61,90.09)..controls(48.39,87.5)and(47.66,84.87)..(47.3,83.52)..controls(46.95,82.17)and(46.97,82.1)..(46.81,83.81)--cycle;
\path[fill=pwSeq] (84.61,107.12)..controls(87.34,105.54)and(91.27,102.4)..(92,100.02)..controls(92.73,97.64)and(90.27,96.02)..(87.43,96.66)..controls(84.59,97.29)and(81.37,100.18)..(79.87,102.58)..controls(78.38,104.97)and(78.59,106.87)..(79.47,107.8)..controls(80.35,108.73)and(81.88,108.7)..(84.61,107.12)--cycle;
\draw[ipeheavier] (24.99,93.26)..controls(29.92,79.38)and(64.75,79.05)..(81.04,84.2);
\draw[ipeheavier] (24.91,93.54)..controls(36.99,117.26)and(84.99,113.26)..(92.99,93.26);
\node[pwpole] at (25.21,93.44) {};
\node[ipel] at (12.91,85.54) {$p_{1}$};
\node[ipel] at (96.02,97.69) {$p_{2}$};
\pwdisks{1.8}{74.8/107.49}
\node[ipel] at (25.36,77.9) {${\sf S}_1$};
\node[ipel] at (84.06,106.92) {${\sf S}$};
\pwdisks{1.8}{46.98/81.89,60.26/109.77}
\node[ipel] at (18.06,99.14) {${\sf D}^*$};
\node[ipel] at (30.12,110.13) {${\sf S}$};
\node[ipel] at (40.68,88.21) {${\sf L}$};
\pwdisks{1.8}{30.47/100.64}
\path[fill=pwLateral] (92.14,93.63)..controls(90.49,93.08)and(87.26,92.13)..(84.98,90.48)..controls(82.7,88.84)and(81.38,86.5)..(80.86,85.24)..controls(80.35,83.98)and(80.65,83.79)..(82,84.05)..controls(83.36,84.31)and(85.77,85)..(87.93,86.81)..controls(90.09,88.62)and(92,91.54)..(92.92,92.93)..controls(93.84,94.32)and(93.78,94.18)..(92.14,93.63)--cycle;
\node[pwpole] at (92.86,93.62) {};
\pwdisks{1.8}{81.25/84.44}
\node[ipel] at (89.22,80.32) {${\sf L}^*$};
\node[ipel] at (64.47,89.76) {${\sf F}$};
\path[fill=pwSeq] (34.48,45.08)..controls(35.7,45.55)and(36.25,45.42)..(37.34,44.22)..controls(38.43,43.02)and(40.06,40.75)..(39.85,38.96)..controls(39.63,37.17)and(37.56,35.86)..(35.52,36.51)..controls(33.48,37.17)and(31.46,39.8)..(31.41,41.65)..controls(31.35,43.51)and(33.25,44.6)..(34.48,45.08)--cycle;
\node[ipel] at (30.86,46.09) {${\sf S}$};
\path[fill=pwLock] (59.52,46.23)..controls(54.98,52.39)and(56.33,54.8)..(58.02,55.69)..controls(59.72,56.58)and(61.75,55.95)..(62.22,54.57)..controls(62.7,53.18)and(61.63,51.03)..(59.78,46.62);
\path[fill=pwPencilFill] (35.82,33.89)..controls(38.89,35.65)and(41.03,37.51)..(41.63,39.36)..controls(42.23,41.22)and(41.3,43.06)..(42.15,44.49)..controls(43,45.91)and(45.64,46.93)..(48.69,47.35)..controls(51.74,47.78)and(55.22,47.63)..(57.17,47.16)..controls(59.13,46.7)and(59.58,45.93)..(57.16,43.05)..controls(54.75,40.18)and(49.49,35.19)..(43.6,32.48)..controls(37.71,29.78)and(31.2,29.35)..(27.96,29.13)..controls(24.72,28.9)and(24.73,28.88)..(26.74,29.69)..controls(28.75,30.5)and(32.75,32.14)..(35.82,33.89)--cycle;
\pwdisks{1.8}{41.6/42.62}
\node[ipel] at (44.39,35.57) {${\sf P}$};
\node[ipel] at (63.57,49.88) {${\sf H}$};
\path[fill=pwZone] (59.85,41.91)..controls(59.05,39.05)and(57.4,33.4)..(55.52,29.27)..controls(53.65,25.15)and(51.55,22.54)..(50.19,20.65)..controls(48.84,18.76)and(48.22,17.6)..(47.83,17.02)..controls(47.44,16.45)and(47.28,16.46)..(47.67,15.82)..controls(48.06,15.18)and(49,13.87)..(54.59,13.23)..controls(60.18,12.59)and(70.43,12.62)..(76.18,13.58)..controls(81.93,14.54)and(83.19,16.41)..(82.89,17.88)..controls(82.59,19.35)and(80.74,20.42)..(79.33,22.59)..controls(77.93,24.76)and(76.98,28.04)..(76.4,30.89)..controls(75.83,33.73)and(75.64,36.13)..(75.46,38.07)..controls(75.27,40.01)and(75.09,41.48)..(74.97,42.34)..controls(74.85,43.2)and(74.79,43.45)..(74.8,43.89)..controls(74.82,44.34)and(74.91,44.97)..(72.95,45.73)..controls(71,46.48)and(67,47.36)..(64.6,47.24)..controls(62.2,47.13)and(61.4,46.02)..(61.01,45.43)..controls(60.63,44.85)and(60.66,44.77)..(59.85,41.91)--cycle;
\path[fill=pwDoor] (18.38,45.1)..controls(16.22,42.25)and(15.04,37.85)..(16.46,34.98)..controls(17.87,32.11)and(21.87,30.78)..(23.87,30.11)..controls(25.87,29.44)and(25.87,29.44)..(27.06,30.13)..controls(28.25,30.82)and(30.63,32.2)..(30.8,35.72)..controls(30.96,39.24)and(28.92,44.9)..(26.31,47.08)..controls(23.71,49.26)and(20.55,47.96)..(18.38,45.1)--cycle;
\path[fill=pwSeq] (35.36,25.93)..controls(37.11,25.21)and(37.81,24.76)..(39.53,23.91)..controls(41.25,23.06)and(43.98,21.81)..(45.44,20.06)..controls(46.91,18.31)and(47.1,16.06)..(43.48,16)..controls(39.86,15.94)and(32.43,18.07)..(29.21,20.55)..controls(25.99,23.02)and(26.99,25.83)..(28.89,26.74)..controls(30.79,27.65)and(33.6,26.66)..(35.36,25.93)--cycle;
\path[fill=pwCrossFill] (46.81,19.81)..controls(46.65,21.51)and(46.3,25)..(47.14,28)..controls(47.98,31.01)and(50,33.55)..(52.45,36.48)..controls(54.9,39.42)and(57.78,42.76)..(59.14,44.38)..controls(60.5,46.01)and(60.33,45.91)..(60.34,45.89)..controls(60.35,45.88)and(60.52,45.93)..(59.53,43.92)..controls(58.55,41.9)and(56.4,37.82)..(54.48,34.51)..controls(52.55,31.2)and(50.83,28.67)..(49.61,26.09)..controls(48.39,23.5)and(47.66,20.87)..(47.3,19.52)..controls(46.95,18.17)and(46.97,18.1)..(46.81,19.81)--cycle;
\path[fill=pwSeq] (84.61,43.12)..controls(87.34,41.54)and(91.27,38.4)..(92,36.02)..controls(92.73,33.64)and(90.27,32.02)..(87.43,32.66)..controls(84.59,33.29)and(81.37,36.18)..(79.87,38.58)..controls(78.38,40.97)and(78.59,42.87)..(79.47,43.8)..controls(80.35,44.73)and(81.88,44.7)..(84.61,43.12)--cycle;
\draw[ipeheavier] (24.99,29.26)..controls(29.92,15.38)and(64.75,15.05)..(81.04,20.2);
\draw[ipeheavier] (24.91,29.54)..controls(36.99,53.26)and(84.99,49.26)..(92.99,29.26);
\node[pwpole] at (25.21,29.44) {};
\node[ipel] at (12.91,21.54) {$p_{1}$};
\node[ipel] at (96.02,33.69) {$p_{2}$};
\pwdisks{1.8}{74.8/43.49}
\node[ipel] at (25.36,13.9) {${\sf S}_1$};
\node[ipel] at (84.06,42.92) {${\sf S}$};
\pwdisks{1.8}{46.98/17.89,60.26/45.77}
\node[ipel] at (18.06,35.14) {${\sf D}^*$};
\node[ipel] at (40.68,24.21) {${\sf L}$};
\pwdisks{1.8}{30.47/36.64,81.25/20.44}
\node[ipel] at (89.18,5.14) {${\sf R}_{1}$};
\node[ipel] at (63.53,25.58) {${\sf F}$};
\path[fill=pwCat] (82.22,11.75)--(89.5,5.67)--(88.92,0.2)--(83.4,1.83)--cycle;
\pwdisks{1.8}{82.52/11.71}
\path[fill=pwSeq] (146.48,45.08)..controls(147.7,45.55)and(148.25,45.42)..(149.34,44.22)..controls(150.43,43.02)and(152.06,40.75)..(151.84,38.96)..controls(151.63,37.17)and(149.56,35.86)..(147.52,36.51)..controls(145.48,37.17)and(143.46,39.8)..(143.4,41.65)..controls(143.35,43.51)and(145.25,44.6)..(146.48,45.08)--cycle;
\node[ipel] at (142.86,46.09) {${\sf S}$};
\path[fill=pwLock] (171.52,46.23)..controls(166.98,52.39)and(168.33,54.8)..(170.02,55.69)..controls(171.72,56.58)and(173.75,55.95)..(174.22,54.57)..controls(174.7,53.18)and(173.63,51.03)..(171.78,46.62);
\path[fill=pwPencilFill] (147.82,33.89)..controls(150.89,35.65)and(153.03,37.51)..(153.63,39.36)..controls(154.23,41.22)and(153.3,43.06)..(154.15,44.49)..controls(155,45.91)and(157.64,46.93)..(160.69,47.35)..controls(163.74,47.78)and(167.22,47.63)..(169.17,47.16)..controls(171.13,46.7)and(171.58,45.93)..(169.16,43.05)..controls(166.75,40.18)and(161.49,35.19)..(155.6,32.48)..controls(149.71,29.78)and(143.2,29.35)..(139.96,29.13)..controls(136.72,28.9)and(136.73,28.88)..(138.74,29.69)..controls(140.75,30.5)and(144.75,32.14)..(147.82,33.89)--cycle;
\pwdisks{1.8}{153.61/42.62}
\node[ipel] at (156.39,35.57) {${\sf P}$};
\node[ipel] at (175.57,49.88) {${\sf H}$};
\path[fill=pwZone] (171.85,41.91)..controls(171.05,39.05)and(169.4,33.4)..(167.52,29.27)..controls(165.65,25.15)and(163.55,22.54)..(162.19,20.65)..controls(160.84,18.76)and(160.22,17.6)..(159.83,17.02)..controls(159.44,16.45)and(159.28,16.46)..(159.67,15.82)..controls(160.06,15.18)and(161,13.87)..(166.59,13.23)..controls(172.18,12.59)and(182.43,12.62)..(188.18,13.58)..controls(193.93,14.54)and(195.19,16.41)..(194.89,17.88)..controls(194.59,19.35)and(192.74,20.42)..(191.33,22.59)..controls(189.93,24.76)and(188.98,28.04)..(188.4,30.89)..controls(187.83,33.73)and(187.64,36.13)..(187.46,38.07)..controls(187.27,40.01)and(187.09,41.48)..(186.97,42.34)..controls(186.85,43.2)and(186.79,43.45)..(186.8,43.89)..controls(186.82,44.34)and(186.91,44.97)..(184.95,45.73)..controls(183,46.48)and(179,47.36)..(176.6,47.24)..controls(174.2,47.13)and(173.4,46.02)..(173.01,45.43)..controls(172.63,44.85)and(172.66,44.77)..(171.85,41.91)--cycle;
\path[fill=pwDoor] (130.38,45.1)..controls(128.22,42.25)and(127.05,37.85)..(128.46,34.98)..controls(129.87,32.11)and(133.87,30.78)..(135.87,30.11)..controls(137.87,29.44)and(137.87,29.44)..(139.06,30.13)..controls(140.25,30.82)and(142.63,32.2)..(142.8,35.72)..controls(142.96,39.24)and(140.92,44.9)..(138.31,47.08)..controls(135.71,49.26)and(132.55,47.96)..(130.38,45.1)--cycle;
\path[fill=pwSeq] (147.36,25.93)..controls(149.11,25.21)and(149.81,24.76)..(151.53,23.91)..controls(153.25,23.06)and(155.98,21.81)..(157.44,20.06)..controls(158.91,18.31)and(159.1,16.06)..(155.48,16)..controls(151.86,15.94)and(144.43,18.07)..(141.21,20.55)..controls(137.99,23.02)and(138.99,25.83)..(140.89,26.74)..controls(142.79,27.65)and(145.6,26.66)..(147.36,25.93)--cycle;
\path[fill=pwCrossFill] (158.81,19.81)..controls(158.65,21.51)and(158.3,25)..(159.14,28)..controls(159.98,31.01)and(162,33.55)..(164.45,36.48)..controls(166.9,39.42)and(169.78,42.76)..(171.14,44.38)..controls(172.5,46.01)and(172.33,45.91)..(172.34,45.89)..controls(172.35,45.88)and(172.52,45.93)..(171.53,43.92)..controls(170.55,41.9)and(168.4,37.82)..(166.48,34.51)..controls(164.55,31.2)and(162.83,28.67)..(161.61,26.09)..controls(160.39,23.5)and(159.66,20.87)..(159.3,19.52)..controls(158.95,18.17)and(158.97,18.1)..(158.81,19.81)--cycle;
\path[fill=pwSeq] (196.61,43.12)..controls(199.34,41.54)and(203.27,38.4)..(204,36.02)..controls(204.73,33.64)and(202.27,32.02)..(199.43,32.66)..controls(196.59,33.29)and(193.37,36.18)..(191.87,38.58)..controls(190.38,40.97)and(190.59,42.87)..(191.47,43.8)..controls(192.35,44.73)and(193.88,44.7)..(196.61,43.12)--cycle;
\draw[ipeheavier] (136.99,29.26)..controls(141.92,15.38)and(176.75,15.05)..(193.04,20.2);
\draw[ipeheavier] (136.91,29.54)..controls(148.99,53.26)and(196.99,49.26)..(204.99,29.26);
\node[pwpole] at (137.21,29.44) {};
\node[ipel] at (124.91,21.54) {$p_{1}$};
\node[ipel] at (208.02,33.69) {$p_{2}$};
\pwdisks{1.8}{186.8/43.49}
\node[ipel] at (137.36,13.9) {${\sf S}_1$};
\node[ipel] at (196.06,42.92) {${\sf S}$};
\pwdisks{1.8}{158.98/17.89,172.26/45.77}
\node[ipel] at (130.06,35.14) {${\sf D}^*$};
\node[ipel] at (152.68,24.21) {${\sf L}$};
\pwdisks{1.8}{142.47/36.64,193.25/20.44}
\node[ipel] at (201.18,5.14) {${\sf R}_{1}$};
\node[ipel] at (175.53,25.58) {${\sf F}$};
\path[fill=pwCat] (194.22,11.75)--(201.5,5.67)--(200.92,0.2)--(195.4,1.83)--cycle;
\pwdisks{1.8}{194.52/11.71}
\draw[ipeheavier] (92.79,29.92)--(81.29,20.35)--(82.57,12.14);
\draw[ipeheavier] (194.47,11.47)--(193.01,20.69)--(205.15,19.53)--(204.86,29.9);
\node[pwpole] at (204.86,29.62) {};
\pwdisks{1.8}{205.17/19.63}
\node[pwpole] at (92.86,29.62) {};
\path[fill=pwLock] (171.86,110.47)..controls(167.33,116.64)and(168.68,119.04)..(170.37,119.93)..controls(172.06,120.83)and(174.09,120.2)..(174.57,118.81)..controls(175.05,117.42)and(173.97,115.27)..(172.12,110.86);
\path[fill=pwPencilFill] (148.17,98.14)..controls(151.24,99.89)and(153.37,101.75)..(153.98,103.61)..controls(154.58,105.46)and(153.65,107.3)..(154.5,108.73)..controls(155.35,110.16)and(157.98,111.17)..(161.03,111.6)..controls(164.09,112.03)and(167.56,111.87)..(169.52,111.41)..controls(171.48,110.95)and(171.92,110.18)..(169.51,107.3)..controls(167.1,104.42)and(161.83,99.43)..(155.95,96.73)..controls(150.06,94.02)and(143.55,93.59)..(140.31,93.37)..controls(137.06,93.15)and(137.08,93.12)..(139.09,93.93)..controls(141.1,94.74)and(145.1,96.39)..(148.17,98.14)--cycle;
\pwdisks{1.8}{153.95/106.86}
\node[ipel] at (156.74,99.81) {${\sf P}$};
\node[ipel] at (175.92,114.12) {${\sf H}$};
\path[fill=pwSeq] (145.73,109.11)..controls(146.96,109.59)and(147.51,109.46)..(148.6,108.26)..controls(149.68,107.06)and(151.32,104.79)..(151.1,103)..controls(150.88,101.21)and(148.82,99.9)..(146.78,100.55)..controls(144.73,101.21)and(142.72,103.84)..(142.66,105.69)..controls(142.6,107.55)and(144.51,108.64)..(145.73,109.11)--cycle;
\path[fill=pwDoor] (130.38,109.1)..controls(128.22,106.25)and(127.05,101.85)..(128.46,98.98)..controls(129.87,96.11)and(133.87,94.78)..(135.87,94.11)..controls(137.87,93.44)and(137.87,93.44)..(139.06,94.13)..controls(140.25,94.82)and(142.63,96.2)..(142.8,99.72)..controls(142.96,103.24)and(140.92,108.9)..(138.31,111.08)..controls(135.71,113.26)and(132.55,111.96)..(130.38,109.1)--cycle;
\path[fill=pwZone] (171.33,107.09)..controls(170.52,104.22)and(168.88,98.58)..(167,94.45)..controls(165.13,90.32)and(163.03,87.72)..(161.67,85.83)..controls(160.32,83.94)and(159.7,82.77)..(159.31,82.2)..controls(158.92,81.62)and(158.76,81.64)..(159.15,81)..controls(159.53,80.35)and(160.48,79.04)..(164.95,78.57)..controls(169.43,78.1)and(177.45,78.47)..(183.61,78.66)..controls(189.77,78.85)and(194.08,78.86)..(195.55,79.72)..controls(197.02,80.58)and(195.65,82.29)..(194.31,83.59)..controls(192.97,84.88)and(191.66,85.77)..(190.54,87.85)..controls(189.41,89.94)and(188.46,93.22)..(187.88,96.06)..controls(187.31,98.91)and(187.12,101.31)..(186.94,103.25)..controls(186.75,105.18)and(186.57,106.65)..(186.45,107.51)..controls(186.33,108.38)and(186.27,108.63)..(186.28,109.07)..controls(186.3,109.51)and(186.39,110.15)..(184.43,110.91)..controls(182.48,111.66)and(178.48,112.53)..(176.08,112.42)..controls(173.68,112.3)and(172.88,111.2)..(172.49,110.61)..controls(172.11,110.02)and(172.14,109.95)..(171.33,107.09)--cycle;
\path[fill=pwSeq] (147.36,89.93)..controls(149.11,89.21)and(149.81,88.76)..(151.53,87.91)..controls(153.25,87.06)and(155.98,85.81)..(157.44,84.06)..controls(158.91,82.31)and(159.1,80.06)..(155.48,80)..controls(151.86,79.94)and(144.43,82.07)..(141.21,84.55)..controls(137.99,87.02)and(138.99,89.83)..(140.89,90.74)..controls(142.79,91.65)and(145.6,90.66)..(147.36,89.93)--cycle;
\path[fill=pwCrossFill] (158.81,83.81)..controls(158.65,85.51)and(158.3,89)..(159.14,92)..controls(159.98,95.01)and(162,97.55)..(164.45,100.48)..controls(166.9,103.42)and(169.78,106.76)..(171.14,108.38)..controls(172.5,110.01)and(172.33,109.91)..(172.34,109.89)..controls(172.35,109.88)and(172.52,109.93)..(171.53,107.92)..controls(170.55,105.9)and(168.4,101.82)..(166.48,98.51)..controls(164.55,95.2)and(162.83,92.67)..(161.61,90.09)..controls(160.39,87.5)and(159.66,84.87)..(159.3,83.52)..controls(158.95,82.17)and(158.97,82.1)..(158.81,83.81)--cycle;
\path[fill=pwSeq] (196.61,107.12)..controls(199.34,105.54)and(203.27,102.4)..(204,100.02)..controls(204.73,97.64)and(202.27,96.02)..(199.43,96.66)..controls(196.59,97.29)and(193.37,100.18)..(191.87,102.58)..controls(190.38,104.97)and(190.59,106.87)..(191.47,107.8)..controls(192.35,108.73)and(193.88,108.7)..(196.61,107.12)--cycle;
\draw[ipeheavier] (136.99,93.26)..controls(141.92,79.38)and(176.75,79.05)..(193.04,84.2);
\draw[ipeheavier] (136.91,93.54)..controls(148.99,117.26)and(196.99,113.26)..(204.99,93.26);
\node[pwpole] at (137.21,93.44) {};
\node[ipel] at (124.91,85.54) {$p_{1}$};
\node[ipel] at (208.02,97.69) {$p_{2}$};
\pwdisks{1.8}{186.8/107.49}
\node[ipel] at (137.36,77.9) {${\sf S}_1$};
\node[ipel] at (196.06,106.92) {${\sf S}$};
\pwdisks{1.8}{158.98/81.89,172.26/109.77}
\node[ipel] at (130.06,99.14) {${\sf D}^*$};
\node[ipel] at (142.12,110.13) {${\sf S}$};
\node[ipel] at (152.68,88.21) {${\sf L}$};
\pwdisks{1.8}{142.47/100.64}
\path[fill=pwLateral] (204.14,93.63)..controls(202.49,93.08)and(199.26,92.13)..(196.98,90.48)..controls(194.7,88.84)and(193.38,86.5)..(192.86,85.24)..controls(192.35,83.98)and(192.65,83.79)..(194,84.05)..controls(195.36,84.31)and(197.77,85)..(199.93,86.81)..controls(202.09,88.62)and(204,91.54)..(204.92,92.93)..controls(205.84,94.32)and(205.78,94.18)..(204.14,93.63)--cycle;
\node[pwpole] at (204.86,93.62) {};
\pwdisks{1.8}{193.25/84.44}
\node[ipel] at (201.22,80.32) {${\sf L}^*$};
\node[ipel] at (176.47,89.76) {${\sf F}$};
\node[ipel] at (203.3,69.04) {${\sf R}_{1}$};
\path[fill=pwCat] (196.34,75.65)--(203.63,69.56)--(203.05,64.1)--(197.53,65.73)--cycle;
\pwdisks{1.8}{196.64/75.6}
\draw[ipeheavier] (193.54,84.03)--(196.54,75.37);
\node[ipel] at (208.17,13.13) {$x$};}
\pwdeffig{IB33a}{%
\useasboundingbox (0,0) rectangle (112.66,56.69);
\path[fill=pwSeq] (64.82,17.02)..controls(65.62,17.49)and(67.09,18.04)..(68.11,17.62)..controls(69.12,17.2)and(69.66,15.82)..(69.8,14.4)..controls(69.93,12.98)and(69.65,11.52)..(68.96,10.89)..controls(68.27,10.26)and(67.18,10.46)..(66.33,10.39)..controls(65.48,10.33)and(64.87,9.99)..(64.5,10.84)..controls(64.12,11.69)and(63.96,13.71)..(63.94,14.93)..controls(63.92,16.14)and(64.03,16.54)..(64.82,17.02)--cycle;
\path[fill=pwPencilFill] (81.66,22.62)..controls(78.8,21.5)and(77.63,20.69)..(77.44,18.95)..controls(77.25,17.22)and(78.03,14.57)..(77.36,12.87)..controls(76.68,11.18)and(74.54,10.43)..(72.98,10.52)..controls(71.41,10.6)and(70.42,11.51)..(69.93,13.79)..controls(69.43,16.08)and(69.45,19.73)..(70.41,22.9)..controls(71.37,26.06)and(73.29,28.73)..(77.08,29.27)..controls(80.88,29.81)and(86.55,28.2)..(89.63,27.4)..controls(92.7,26.6)and(93.17,26.59)..(91.12,25.88)..controls(89.08,25.16)and(84.52,23.74)..(81.66,22.62)--cycle;
\path[fill=pwSeq] (82.36,20.19)..controls(83.38,19.92)and(83.79,19.41)..(84.17,18.01)..controls(84.56,16.62)and(84.91,14.35)..(84.43,13.32)..controls(83.95,12.28)and(82.64,12.49)..(81.86,12.77)..controls(81.07,13.05)and(80.81,13.42)..(80.27,14.73)..controls(79.73,16.04)and(78.92,18.29)..(79.32,19.39)..controls(79.72,20.5)and(81.34,20.47)..(82.36,20.19)--cycle;
\path[fill=pwLock] (49.69,42.88)..controls(47.08,48.34)and(47.48,50.82)..(48.48,51.94)..controls(49.48,53.06)and(51.07,52.82)..(51.97,51.39)..controls(52.87,49.96)and(53.07,47.33)..(49.95,43.27);
\path[fill=pwSeq] (53.94,46.24)..controls(54.97,46.76)and(56.9,47.4)..(58.12,46.98)..controls(59.33,46.56)and(59.82,45.08)..(59.72,43.61)..controls(59.62,42.14)and(58.94,40.68)..(58.05,40.05)..controls(57.16,39.43)and(56.07,39.63)..(55.22,39.56)..controls(54.37,39.49)and(53.76,39.16)..(53.39,40.01)..controls(53.01,40.86)and(52.85,42.88)..(52.83,44.1)..controls(52.81,45.31)and(52.92,45.71)..(53.94,46.24)--cycle;
\path[fill=pwPencilFill] (36.87,31.14)..controls(39.93,32.9)and(42.07,34.76)..(42.68,36.61)..controls(43.28,38.47)and(42.35,40.31)..(42.44,41.54)..controls(42.53,42.77)and(43.64,43.38)..(44.95,43.66)..controls(46.26,43.94)and(47.77,43.88)..(49.02,42.59)..controls(50.27,41.3)and(51.26,38.78)..(50.59,36.05)..controls(49.92,33.32)and(47.6,30.39)..(43.18,28.71)..controls(38.76,27.02)and(32.25,26.6)..(29.01,26.37)..controls(25.76,26.15)and(25.78,26.13)..(27.79,26.94)..controls(29.8,27.75)and(33.8,29.39)..(36.87,31.14)--cycle;
\path[fill=pwSeq] (36.18,42.57)..controls(37.41,43.05)and(37.96,42.92)..(39.05,41.71)..controls(40.13,40.51)and(41.76,38.24)..(41.55,36.45)..controls(41.33,34.66)and(39.27,33.35)..(37.22,34.01)..controls(35.18,34.66)and(33.16,37.29)..(33.11,39.15)..controls(33.05,41)and(34.95,42.09)..(36.18,42.57)--cycle;
\path[fill=pwDoor] (92.72,25.07)..controls(90.91,24.01)and(88.06,21.68)..(86.8,20.36)..controls(85.54,19.04)and(85.86,18.73)..(87.91,16.48)..controls(89.96,14.22)and(93.73,10.02)..(97.78,9.95)..controls(101.83,9.88)and(106.15,13.94)..(105.91,17.26)..controls(105.67,20.58)and(100.87,23.16)..(98.08,24.55)..controls(95.3,25.94)and(94.53,26.14)..(92.72,25.07)--cycle;
\path[fill=pwDoor] (19.02,41.38)..controls(16.73,38.81)and(15.56,34.4)..(16.98,31.54)..controls(18.39,28.67)and(22.39,27.33)..(24.39,26.67)..controls(26.39,26)and(26.39,26)..(27.84,26.89)..controls(29.3,27.78)and(32.2,29.56)..(32.49,32.8)..controls(32.77,36.04)and(30.43,40.75)..(27.56,42.73)..controls(24.69,44.71)and(21.3,43.96)..(19.02,41.38)--cycle;
\path[fill=pwZone] (59.85,39.64)..controls(59.04,36.78)and(57.39,31.13)..(55.52,27.01)..controls(53.65,22.88)and(51.55,20.27)..(50.19,18.39)..controls(48.83,16.5)and(48.22,15.33)..(47.83,14.75)..controls(47.44,14.18)and(47.27,14.2)..(47.66,13.55)..controls(48.05,12.91)and(48.99,11.6)..(50.77,11.12)..controls(52.55,10.64)and(55.17,11)..(56.99,11.24)..controls(58.82,11.49)and(59.85,11.62)..(60.73,12.59)..controls(61.62,13.55)and(62.36,15.34)..(63.81,18.07)..controls(65.25,20.81)and(67.4,24.49)..(69.46,27.68)..controls(71.52,30.87)and(73.48,33.57)..(74.38,35.65)..controls(75.27,37.74)and(75.09,39.21)..(74.97,40.07)..controls(74.84,40.93)and(74.79,41.18)..(74.8,41.63)..controls(74.81,42.07)and(74.9,42.71)..(72.95,43.46)..controls(70.99,44.22)and(66.99,45.09)..(64.6,44.97)..controls(62.2,44.86)and(61.39,43.76)..(61.01,43.17)..controls(60.63,42.58)and(60.66,42.5)..(59.85,39.64)--cycle;
\path[fill=pwSeq] (35.87,22.49)..controls(37.63,21.77)and(38.33,21.32)..(40.05,20.47)..controls(41.76,19.62)and(44.5,18.37)..(45.96,16.62)..controls(47.42,14.87)and(47.62,12.61)..(44,12.55)..controls(40.38,12.49)and(32.95,14.63)..(29.73,17.1)..controls(26.51,19.58)and(27.5,22.39)..(29.41,23.3)..controls(31.31,24.21)and(34.12,23.22)..(35.87,22.49)--cycle;
\path[fill=pwCrossFill] (47.33,16.36)..controls(47.17,18.07)and(46.82,21.55)..(47.66,24.56)..controls(48.49,27.57)and(50.52,30.11)..(52.97,33.04)..controls(55.42,35.98)and(58.3,39.32)..(59.65,40.94)..controls(61.01,42.57)and(60.85,42.47)..(60.86,42.45)..controls(60.86,42.43)and(61.03,42.49)..(60.05,40.48)..controls(59.06,38.46)and(56.92,34.37)..(54.99,31.07)..controls(53.06,27.76)and(51.35,25.22)..(50.13,22.64)..controls(48.9,20.06)and(48.17,17.43)..(47.82,16.08)..controls(47.47,14.73)and(47.49,14.66)..(47.33,16.36)--cycle;
\path[fill=pwSeq] (85.13,39.68)..controls(87.86,38.09)and(91.78,34.96)..(92.52,32.58)..controls(93.25,30.2)and(90.78,28.58)..(87.94,29.21)..controls(85.1,29.85)and(81.89,32.74)..(80.39,35.13)..controls(78.89,37.53)and(79.11,39.42)..(79.99,40.36)..controls(80.86,41.29)and(82.4,41.26)..(85.13,39.68)--cycle;
\draw[ipeheavier] (25.5,25.82)..controls(29.5,9.82)and(89.5,9.82)..(93.5,25.82);
\draw[ipeheavier] (25.42,26.1)..controls(37.5,49.82)and(85.5,45.82)..(93.5,25.82);
\node[pwpole] at (25.73,26.00) {};
\node[pwpole] at (93.38,26.18) {};
\node[ipel] at (13.42,18.1) {$p_{1}$};
\node[ipel] at (96.54,30.25) {$p_{2}$};
\pwdisks{1.8}{75.32/40.05}
\node[ipel] at (25.88,10.46) {${\sf S}_1$};
\node[ipel] at (84.57,39.48) {${\sf S}$};
\pwdisks{1.8}{47.5/14.45,60.77/42.32}
\node[ipel] at (60.33,24.94) {${\sf F}$};
\node[ipel] at (18.57,31.7) {${\sf D}^*$};
\pwdisks{1.8}{32.17/34.41}
\node[ipel] at (30.63,42.69) {${\sf S}$};
\node[ipel] at (41.2,20.77) {${\sf L}$};
\pwdisks{1.8}{42.65/39.87,50.27/41.73}
\node[ipel] at (40.42,45.81) {${\sf H}$};
\node[ipel] at (53.91,48.77) {${\sf S}_1$};
\pwdisks{1.8}{86.08/18.66}
\node[ipel] at (83.28,4.84) {${\sf S}$};
\pwdisks{1.8}{61.43/14.03}
\node[ipel] at (73.58,20.99) {${\sf P}$};
\pwdisks{1.8}{69.84/14.37,77.15/15.69}
\node[ipel] at (63.24,2.49) {${\sf S}_1$};
\node[ipel] at (92.05,14.16) {${\sf D}^*$};
\node[ipel] at (42.8,30.5) {${\sf P}$};}
\pwdeffig{IB33b}{%
\useasboundingbox (0,0) rectangle (112.66,56.09);
\path[fill=pwPencilFill] (36.87,31.14)..controls(39.93,32.9)and(42.07,34.76)..(42.68,36.61)..controls(43.28,38.47)and(42.35,40.31)..(42.44,41.54)..controls(42.53,42.77)and(43.64,43.38)..(46.91,43.72)..controls(50.18,44.06)and(55.6,44.12)..(58.16,43.74)..controls(60.72,43.37)and(60.42,42.55)..(57.8,39.77)..controls(55.17,36.98)and(50.22,32.21)..(44.49,29.62)..controls(38.76,27.02)and(32.25,26.6)..(29.01,26.37)..controls(25.76,26.15)and(25.78,26.13)..(27.79,26.94)..controls(29.8,27.75)and(33.8,29.39)..(36.87,31.14)--cycle;
\path[fill=pwLock] (60.48,43.17)..controls(57.87,48.64)and(58.27,51.12)..(59.27,52.24)..controls(60.27,53.36)and(61.86,53.12)..(62.76,51.69)..controls(63.66,50.26)and(63.86,47.63)..(60.74,43.57);
\path[fill=pwSeq] (64.82,17.02)..controls(65.62,17.49)and(67.09,18.04)..(68.11,17.62)..controls(69.12,17.2)and(69.66,15.82)..(69.8,14.4)..controls(69.93,12.98)and(69.65,11.52)..(68.96,10.89)..controls(68.27,10.26)and(67.18,10.46)..(66.33,10.39)..controls(65.48,10.33)and(64.87,9.99)..(64.5,10.84)..controls(64.12,11.69)and(63.96,13.71)..(63.94,14.93)..controls(63.92,16.14)and(64.03,16.54)..(64.82,17.02)--cycle;
\path[fill=pwPencilFill] (81.66,22.62)..controls(78.8,21.5)and(77.63,20.69)..(77.44,18.95)..controls(77.25,17.22)and(78.03,14.57)..(77.36,12.87)..controls(76.68,11.18)and(74.54,10.43)..(72.98,10.52)..controls(71.41,10.6)and(70.42,11.51)..(69.93,13.79)..controls(69.43,16.08)and(69.45,19.73)..(70.41,22.9)..controls(71.37,26.06)and(73.29,28.73)..(77.08,29.27)..controls(80.88,29.81)and(86.55,28.2)..(89.63,27.4)..controls(92.7,26.6)and(93.17,26.59)..(91.12,25.88)..controls(89.08,25.16)and(84.52,23.74)..(81.66,22.62)--cycle;
\path[fill=pwSeq] (82.36,20.19)..controls(83.38,19.92)and(83.79,19.41)..(84.17,18.01)..controls(84.56,16.62)and(84.91,14.35)..(84.43,13.32)..controls(83.95,12.28)and(82.64,12.49)..(81.86,12.77)..controls(81.07,13.05)and(80.81,13.42)..(80.27,14.73)..controls(79.73,16.04)and(78.92,18.29)..(79.32,19.39)..controls(79.72,20.5)and(81.34,20.47)..(82.36,20.19)--cycle;
\path[fill=pwSeq] (36.18,42.57)..controls(37.41,43.05)and(37.96,42.92)..(39.05,41.71)..controls(40.13,40.51)and(41.76,38.24)..(41.55,36.45)..controls(41.33,34.66)and(39.27,33.35)..(37.22,34.01)..controls(35.18,34.66)and(33.16,37.29)..(33.11,39.15)..controls(33.05,41)and(34.95,42.09)..(36.18,42.57)--cycle;
\path[fill=pwDoor] (92.72,25.07)..controls(90.91,24.01)and(88.06,21.68)..(86.8,20.36)..controls(85.54,19.04)and(85.86,18.73)..(87.91,16.48)..controls(89.96,14.22)and(93.73,10.02)..(97.78,9.95)..controls(101.83,9.88)and(106.15,13.94)..(105.91,17.26)..controls(105.67,20.58)and(100.87,23.16)..(98.08,24.55)..controls(95.3,25.94)and(94.53,26.14)..(92.72,25.07)--cycle;
\path[fill=pwDoor] (19.02,41.38)..controls(16.73,38.81)and(15.56,34.4)..(16.98,31.54)..controls(18.39,28.67)and(22.39,27.33)..(24.39,26.67)..controls(26.39,26)and(26.39,26)..(27.84,26.89)..controls(29.3,27.78)and(32.2,29.56)..(32.49,32.8)..controls(32.77,36.04)and(30.43,40.75)..(27.56,42.73)..controls(24.69,44.71)and(21.3,43.96)..(19.02,41.38)--cycle;
\path[fill=pwZone] (59.85,39.64)..controls(59.04,36.78)and(57.39,31.13)..(55.52,27.01)..controls(53.65,22.88)and(51.55,20.27)..(50.19,18.39)..controls(48.83,16.5)and(48.22,15.33)..(47.83,14.75)..controls(47.44,14.18)and(47.27,14.2)..(47.66,13.55)..controls(48.05,12.91)and(48.99,11.6)..(50.77,11.12)..controls(52.55,10.64)and(55.17,11)..(56.99,11.24)..controls(58.82,11.49)and(59.85,11.62)..(60.73,12.59)..controls(61.62,13.55)and(62.36,15.34)..(63.81,18.07)..controls(65.25,20.81)and(67.4,24.49)..(69.46,27.68)..controls(71.52,30.87)and(73.48,33.57)..(74.38,35.65)..controls(75.27,37.74)and(75.09,39.21)..(74.97,40.07)..controls(74.84,40.93)and(74.79,41.18)..(74.8,41.63)..controls(74.81,42.07)and(74.9,42.71)..(72.95,43.46)..controls(70.99,44.22)and(66.99,45.09)..(64.6,44.97)..controls(62.2,44.86)and(61.39,43.76)..(61.01,43.17)..controls(60.63,42.58)and(60.66,42.5)..(59.85,39.64)--cycle;
\path[fill=pwSeq] (35.87,22.49)..controls(37.63,21.77)and(38.33,21.32)..(40.05,20.47)..controls(41.76,19.62)and(44.5,18.37)..(45.96,16.62)..controls(47.42,14.87)and(47.62,12.61)..(44,12.55)..controls(40.38,12.49)and(32.95,14.63)..(29.73,17.1)..controls(26.51,19.58)and(27.5,22.39)..(29.41,23.3)..controls(31.31,24.21)and(34.12,23.22)..(35.87,22.49)--cycle;
\path[fill=pwCrossFill] (47.33,16.36)..controls(47.17,18.07)and(46.82,21.55)..(47.66,24.56)..controls(48.49,27.57)and(50.52,30.11)..(52.97,33.04)..controls(55.42,35.98)and(58.3,39.32)..(59.65,40.94)..controls(61.01,42.57)and(60.85,42.47)..(60.86,42.45)..controls(60.86,42.43)and(61.03,42.49)..(60.05,40.48)..controls(59.06,38.46)and(56.92,34.37)..(54.99,31.07)..controls(53.06,27.76)and(51.35,25.22)..(50.13,22.64)..controls(48.9,20.06)and(48.17,17.43)..(47.82,16.08)..controls(47.47,14.73)and(47.49,14.66)..(47.33,16.36)--cycle;
\path[fill=pwSeq] (85.13,39.68)..controls(87.86,38.09)and(91.78,34.96)..(92.52,32.58)..controls(93.25,30.2)and(90.78,28.58)..(87.94,29.21)..controls(85.1,29.85)and(81.89,32.74)..(80.39,35.13)..controls(78.89,37.53)and(79.11,39.42)..(79.99,40.36)..controls(80.86,41.29)and(82.4,41.26)..(85.13,39.68)--cycle;
\draw[ipeheavier] (25.5,25.82)..controls(29.5,9.82)and(89.5,9.82)..(93.5,25.82);
\draw[ipeheavier] (25.42,26.1)..controls(37.5,49.82)and(85.5,45.82)..(93.5,25.82);
\node[pwpole] at (25.73,26.00) {};
\node[pwpole] at (93.38,26.18) {};
\node[ipel] at (13.42,18.1) {$p_{1}$};
\node[ipel] at (96.54,30.25) {$p_{2}$};
\pwdisks{1.8}{75.32/40.05}
\node[ipel] at (25.88,10.46) {${\sf S}_1$};
\node[ipel] at (84.57,39.48) {${\sf S}$};
\pwdisks{1.8}{47.5/14.45,60.77/42.32}
\node[ipel] at (60.33,24.94) {${\sf F}$};
\node[ipel] at (18.57,31.7) {${\sf D}^*$};
\pwdisks{1.8}{32.17/34.41}
\node[ipel] at (30.63,42.69) {${\sf S}$};
\node[ipel] at (41.2,20.77) {${\sf L}$};
\pwdisks{1.8}{42.65/39.87}
\pwdisks{1.8}{86.08/18.66}
\node[ipel] at (83.28,4.84) {${\sf S}$};
\pwdisks{1.8}{61.43/14.03}
\node[ipel] at (73.58,20.99) {${\sf P}$};
\pwdisks{1.8}{69.84/14.37,77.15/15.69}
\node[ipel] at (63.24,2.49) {${\sf S}_1$};
\node[ipel] at (92.05,14.16) {${\sf D}^*$};
\node[ipel] at (64.61,46.17) {${\sf H}$};
\node[ipel] at (43.42,31.09) {${\sf P}$};}
\pwdeffig{IB33c}{%
\useasboundingbox (0,0) rectangle (112.66,53.34);
\path[fill=pwPencilFill] (36.87,28.39)..controls(39.93,30.15)and(42.07,32.01)..(42.68,33.86)..controls(43.28,35.72)and(42.35,37.56)..(42.44,38.79)..controls(42.53,40.02)and(43.64,40.63)..(46.91,40.97)..controls(50.18,41.31)and(55.6,41.37)..(58.16,40.99)..controls(60.72,40.62)and(60.42,39.8)..(57.8,37.02)..controls(55.17,34.23)and(50.22,29.46)..(44.49,26.87)..controls(38.76,24.27)and(32.25,23.85)..(29.01,23.62)..controls(25.76,23.4)and(25.78,23.38)..(27.79,24.19)..controls(29.8,25)and(33.8,26.64)..(36.87,28.39)--cycle;
\path[fill=pwLock] (60.48,40.42)..controls(57.87,45.89)and(58.27,48.37)..(59.27,49.49)..controls(60.27,50.61)and(61.86,50.37)..(62.76,48.94)..controls(63.66,47.51)and(63.86,44.88)..(60.74,40.82);
\path[fill=pwPencilFill] (81.66,19.87)..controls(78.8,18.75)and(77.63,17.94)..(77.44,16.2)..controls(77.25,14.47)and(78.03,11.82)..(75.67,10.46)..controls(73.3,9.1)and(67.78,9.04)..(64.91,9.11)..controls(62.05,9.18)and(61.85,9.39)..(61.73,9.8)..controls(61.62,10.22)and(61.59,10.83)..(63.85,14)..controls(66.11,17.18)and(70.65,22.92)..(75.76,24.99)..controls(80.88,27.06)and(86.55,25.45)..(89.63,24.65)..controls(92.7,23.85)and(93.17,23.84)..(91.12,23.13)..controls(89.08,22.41)and(84.52,20.99)..(81.66,19.87)--cycle;
\path[fill=pwSeq] (82.36,17.44)..controls(83.38,17.17)and(83.79,16.66)..(84.17,15.26)..controls(84.56,13.87)and(84.91,11.6)..(84.43,10.57)..controls(83.95,9.53)and(82.64,9.74)..(81.86,10.02)..controls(81.07,10.3)and(80.81,10.67)..(80.27,11.98)..controls(79.73,13.29)and(78.92,15.54)..(79.32,16.64)..controls(79.72,17.75)and(81.34,17.72)..(82.36,17.44)--cycle;
\path[fill=pwSeq] (36.18,39.82)..controls(37.41,40.3)and(37.96,40.17)..(39.05,38.96)..controls(40.13,37.76)and(41.76,35.49)..(41.55,33.7)..controls(41.33,31.91)and(39.27,30.6)..(37.22,31.26)..controls(35.18,31.91)and(33.16,34.54)..(33.11,36.4)..controls(33.05,38.25)and(34.95,39.34)..(36.18,39.82)--cycle;
\path[fill=pwDoor] (92.72,22.32)..controls(90.91,21.26)and(88.06,18.93)..(86.8,17.61)..controls(85.54,16.29)and(85.86,15.98)..(87.91,13.73)..controls(89.96,11.47)and(93.73,7.27)..(97.78,7.2)..controls(101.83,7.13)and(106.15,11.19)..(105.91,14.51)..controls(105.67,17.83)and(100.87,20.41)..(98.08,21.8)..controls(95.3,23.19)and(94.53,23.39)..(92.72,22.32)--cycle;
\path[fill=pwDoor] (19.02,38.63)..controls(16.73,36.06)and(15.56,31.65)..(16.98,28.79)..controls(18.39,25.92)and(22.39,24.58)..(24.39,23.92)..controls(26.39,23.25)and(26.39,23.25)..(27.84,24.14)..controls(29.3,25.03)and(32.2,26.81)..(32.49,30.05)..controls(32.77,33.29)and(30.43,38)..(27.56,39.98)..controls(24.69,41.96)and(21.3,41.21)..(19.02,38.63)--cycle;
\path[fill=pwZone] (59.85,36.89)..controls(59.04,34.03)and(57.39,28.38)..(55.52,24.26)..controls(53.65,20.13)and(51.55,17.52)..(50.19,15.64)..controls(48.83,13.75)and(48.22,12.58)..(47.83,12)..controls(47.44,11.43)and(47.27,11.45)..(47.66,10.8)..controls(48.05,10.16)and(48.99,8.85)..(50.77,8.37)..controls(52.55,7.89)and(55.17,8.25)..(56.99,8.49)..controls(58.82,8.74)and(59.85,8.87)..(60.73,9.84)..controls(61.62,10.8)and(62.36,12.59)..(63.81,15.32)..controls(65.25,18.06)and(67.4,21.74)..(69.46,24.93)..controls(71.52,28.12)and(73.48,30.82)..(74.38,32.9)..controls(75.27,34.99)and(75.09,36.46)..(74.97,37.32)..controls(74.84,38.18)and(74.79,38.43)..(74.8,38.88)..controls(74.81,39.32)and(74.9,39.96)..(72.95,40.71)..controls(70.99,41.47)and(66.99,42.34)..(64.6,42.22)..controls(62.2,42.11)and(61.39,41.01)..(61.01,40.42)..controls(60.63,39.83)and(60.66,39.75)..(59.85,36.89)--cycle;
\path[fill=pwSeq] (35.87,19.74)..controls(37.63,19.02)and(38.33,18.57)..(40.05,17.72)..controls(41.76,16.87)and(44.5,15.62)..(45.96,13.87)..controls(47.42,12.12)and(47.62,9.86)..(44,9.8)..controls(40.38,9.74)and(32.95,11.88)..(29.73,14.35)..controls(26.51,16.83)and(27.5,19.64)..(29.41,20.55)..controls(31.31,21.46)and(34.12,20.47)..(35.87,19.74)--cycle;
\path[fill=pwCrossFill] (47.33,13.61)..controls(47.17,15.32)and(46.82,18.8)..(47.66,21.81)..controls(48.49,24.82)and(50.52,27.36)..(52.97,30.29)..controls(55.42,33.23)and(58.3,36.57)..(59.65,38.19)..controls(61.01,39.82)and(60.85,39.72)..(60.86,39.7)..controls(60.86,39.68)and(61.03,39.74)..(60.05,37.73)..controls(59.06,35.71)and(56.92,31.62)..(54.99,28.32)..controls(53.06,25.01)and(51.35,22.47)..(50.13,19.89)..controls(48.9,17.31)and(48.17,14.68)..(47.82,13.33)..controls(47.47,11.98)and(47.49,11.91)..(47.33,13.61)--cycle;
\path[fill=pwSeq] (85.13,36.93)..controls(87.86,35.34)and(91.78,32.21)..(92.52,29.83)..controls(93.25,27.45)and(90.78,25.83)..(87.94,26.46)..controls(85.1,27.1)and(81.89,29.99)..(80.39,32.38)..controls(78.89,34.78)and(79.11,36.67)..(79.99,37.61)..controls(80.86,38.54)and(82.4,38.51)..(85.13,36.93)--cycle;
\draw[ipeheavier] (25.5,23.07)..controls(29.5,7.07)and(89.5,7.07)..(93.5,23.07);
\draw[ipeheavier] (25.42,23.35)..controls(37.5,47.07)and(85.5,43.07)..(93.5,23.07);
\node[pwpole] at (25.73,23.25) {};
\node[pwpole] at (93.38,23.43) {};
\node[ipel] at (13.42,15.35) {$p_{1}$};
\node[ipel] at (96.54,27.5) {$p_{2}$};
\pwdisks{1.8}{75.32/37.3}
\node[ipel] at (25.88,7.71) {${\sf S}_1$};
\node[ipel] at (84.57,36.73) {${\sf S}$};
\pwdisks{1.8}{47.5/11.7,60.77/39.57}
\node[ipel] at (60.33,22.19) {${\sf F}$};
\node[ipel] at (18.57,28.95) {${\sf D}^*$};
\pwdisks{1.8}{32.17/31.66}
\node[ipel] at (30.63,39.94) {${\sf S}$};
\node[ipel] at (41.2,18.02) {${\sf L}$};
\pwdisks{1.8}{42.65/37.12}
\pwdisks{1.8}{86.08/15.91}
\node[ipel] at (83.28,2.09) {${\sf S}$};
\pwdisks{1.8}{61.43/11.28,77.15/12.94}
\node[ipel] at (92.05,11.41) {${\sf D}^*$};
\node[ipel] at (64.61,43.42) {${\sf H}$};
\node[ipel] at (70.28,14.64) {${\sf P}$};
\node[ipel] at (44,28.09) {${\sf P}$};}
\pwdeffig{IIA}{%
\useasboundingbox (0,0) rectangle (264.4,68.4);
\path[fill=pwBundle] (15.25,47.53)..controls(13.94,45.46)and(13.35,41.94)..(13.87,38.93)..controls(14.39,35.92)and(16.04,33.41)..(17.34,31.95)..controls(18.65,30.49)and(19.62,30.09)..(21.14,30.57)..controls(22.65,31.04)and(24.69,32.41)..(25.86,35.14)..controls(27.03,37.87)and(27.32,41.95)..(27.31,44.39)..controls(27.3,46.83)and(26.99,47.63)..(25.82,48.43)..controls(24.65,49.23)and(22.64,50.05)..(20.61,50.14)..controls(18.59,50.23)and(16.56,49.6)..(15.25,47.53)--cycle;
\draw[ipeheavier] (12.2,28.2)--(28.2,28.2);
\draw[ipeheavier] (12.2,28.2)--(20.2,32.2)--(28.2,28.2);
\draw[ipeheavier] (12.2,28.2)--(20.2,36.2)--(28.2,28.2);
\draw[ipeheavier] (12.2,28.2)--(20.2,48.2)--(28.2,28.2);
\node[pwpole] at (28.13,28.12) {};
\node[pwpole] at (12.13,28.12) {};
\path[fill=pwBundle] (54.75,47.81)..controls(53.44,45.74)and(52.85,42.23)..(53.37,39.21)..controls(53.9,36.2)and(55.54,33.69)..(56.84,32.24)..controls(58.15,30.78)and(59.13,30.37)..(60.64,30.85)..controls(62.15,31.33)and(64.19,32.7)..(65.36,35.42)..controls(66.53,38.15)and(66.82,42.24)..(66.81,44.68)..controls(66.8,47.12)and(66.49,47.91)..(65.32,48.71)..controls(64.15,49.52)and(62.14,50.33)..(60.11,50.42)..controls(58.09,50.51)and(56.06,49.88)..(54.75,47.81)--cycle;
\draw[ipeheavier] (52.2,28.2)--(68.2,28.2);
\draw[ipeheavier] (52.2,28.2)--(60.2,32.2)--(68.2,28.2);
\draw[ipeheavier] (52.2,28.2)--(60.2,36.2)--(68.2,28.2);
\draw[ipeheavier] (52.2,28.2)--(60.2,48.2)--(68.2,28.2);
\draw[ipeheavier] (52.2,28.2)--(60.2,24.2)--(68.2,28.2);
\path[fill=pwCat] (60.27,24.35)--(63.27,19.33)--(60.86,14.68)--(58.15,19.11)--cycle;
\pwdisks{1.8}{60.2/24.3}
\node[pwpole] at (68.13,28.12) {};
\node[pwpole] at (52.13,28.12) {};
\path[fill=pwBundle] (94.74,47.27)..controls(93.43,45.19)and(92.84,41.68)..(93.36,38.67)..controls(93.89,35.66)and(95.53,33.15)..(96.83,31.69)..controls(98.14,30.23)and(99.12,29.82)..(100.63,30.3)..controls(102.14,30.78)and(104.18,32.15)..(105.35,34.88)..controls(106.52,37.6)and(106.81,41.69)..(106.8,44.13)..controls(106.79,46.57)and(106.48,47.36)..(105.31,48.17)..controls(104.15,48.97)and(102.13,49.78)..(100.1,49.88)..controls(98.08,49.97)and(96.05,49.34)..(94.74,47.27)--cycle;
\path[fill=pwCat] (100.27,12.35)--(103.27,7.33)--(100.86,2.68)--(98.15,7.11)--cycle;
\draw[ipeheavier] (92.2,28.2)--(100.2,12.2)--(108.2,28.2);
\draw[ipeheavier] (92.2,28.2)--(108.2,28.2);
\draw[ipeheavier] (92.2,28.2)--(100.2,32.2)--(108.2,28.2);
\draw[ipeheavier] (92.2,28.2)--(100.2,36.2)--(108.2,28.2);
\draw[ipeheavier] (92.2,28.2)--(100.2,48.2)--(108.2,28.2);
\draw[ipeheavier] (92.2,28.2)--(100.2,24.2)--(108.2,28.2);
\path[fill=pwCat] (100.27,24.35)--(103.27,19.33)--(100.86,14.68)--(98.15,19.11)--cycle;
\pwdisks{1.8}{100.2/24.3}
\node[pwpole] at (108.13,28.12) {};
\node[pwpole] at (92.13,28.12) {};
\pwdisks{1.8}{100.2/12.3}
\node[ipel] at (61.98,7.22) {${\sf R}_{1}$};
\node[ipel] at (108.39,12.17) {$\frac{({\sf R}_{1})^2}{2}$};
\path[fill=pwBundle] (143.25,47.53)..controls(141.94,45.46)and(141.35,41.94)..(141.87,38.93)..controls(142.39,35.92)and(144.04,33.41)..(145.34,31.95)..controls(146.65,30.49)and(147.62,30.09)..(149.14,30.57)..controls(150.65,31.04)and(152.69,32.41)..(153.86,35.14)..controls(155.03,37.87)and(155.32,41.95)..(155.31,44.39)..controls(155.3,46.83)and(154.99,47.63)..(153.82,48.43)..controls(152.65,49.23)and(150.64,50.05)..(148.61,50.14)..controls(146.59,50.23)and(144.56,49.6)..(143.25,47.53)--cycle;
\draw[ipeheavier] (140.2,28.2)--(148.2,32.2)--(156.2,28.2);
\draw[ipeheavier] (140.2,28.2)--(148.2,36.2)--(156.2,28.2);
\draw[ipeheavier] (140.2,28.2)--(148.2,48.2)--(156.2,28.2);
\node[pwpole] at (156.13,28.12) {};
\node[pwpole] at (140.13,28.12) {};
\path[fill=pwBundle] (182.75,47.81)..controls(181.44,45.74)and(180.85,42.23)..(181.37,39.21)..controls(181.9,36.2)and(183.54,33.69)..(184.84,32.24)..controls(186.15,30.78)and(187.13,30.37)..(188.64,30.85)..controls(190.15,31.33)and(192.19,32.7)..(193.36,35.42)..controls(194.53,38.15)and(194.82,42.24)..(194.81,44.68)..controls(194.8,47.12)and(194.49,47.91)..(193.32,48.71)..controls(192.15,49.52)and(190.14,50.33)..(188.11,50.42)..controls(186.09,50.51)and(184.06,49.88)..(182.75,47.81)--cycle;
\draw[ipeheavier] (180.2,28.2)--(188.2,32.2)--(196.2,28.2);
\draw[ipeheavier] (180.2,28.2)--(188.2,36.2)--(196.2,28.2);
\draw[ipeheavier] (180.2,28.2)--(188.2,48.2)--(196.2,28.2);
\draw[ipeheavier] (180.2,28.2)--(188.2,24.2)--(196.2,28.2);
\path[fill=pwCat] (188.27,24.35)--(191.27,19.33)--(188.86,14.68)--(186.15,19.11)--cycle;
\pwdisks{1.8}{188.2/24.3}
\node[pwpole] at (196.13,28.12) {};
\node[pwpole] at (180.13,28.12) {};
\path[fill=pwBundle] (222.74,47.27)..controls(221.43,45.19)and(220.84,41.68)..(221.36,38.67)..controls(221.89,35.66)and(223.53,33.15)..(224.83,31.69)..controls(226.14,30.23)and(227.12,29.82)..(228.63,30.3)..controls(230.14,30.78)and(232.18,32.15)..(233.35,34.88)..controls(234.52,37.6)and(234.81,41.69)..(234.8,44.13)..controls(234.79,46.57)and(234.48,47.36)..(233.31,48.17)..controls(232.15,48.97)and(230.13,49.78)..(228.11,49.88)..controls(226.08,49.97)and(224.06,49.34)..(222.74,47.27)--cycle;
\path[fill=pwCat] (228.27,12.35)--(231.27,7.33)--(228.86,2.68)--(226.15,7.11)--cycle;
\draw[ipeheavier] (220.2,28.2)--(228.2,12.2)--(236.2,28.2);
\draw[ipeheavier] (220.2,28.2)--(228.2,32.2)--(236.2,28.2);
\draw[ipeheavier] (220.2,28.2)--(228.2,36.2)--(236.2,28.2);
\draw[ipeheavier] (220.2,28.2)--(228.2,48.2)--(236.2,28.2);
\draw[ipeheavier] (220.2,28.2)--(228.2,24.2)--(236.2,28.2);
\path[fill=pwCat] (228.27,24.35)--(231.27,19.33)--(228.86,14.68)--(226.15,19.11)--cycle;
\pwdisks{1.8}{228.2/24.3}
\node[pwpole] at (236.13,28.12) {};
\node[pwpole] at (220.13,28.12) {};
\pwdisks{1.8}{228.2/12.3}
\node[ipel] at (189.98,7.22) {${\sf R}_{1}$};
\node[ipel] at (236.39,12.17) {$\frac{({\sf R}_{1})^2}{2}$};
\pwdisks{1.8}{20.2/48.3,20.2/36.3,20.2/32.3,60.2/48.3,60.2/36.3,60.2/32.3,100.2/48.3,100.2/36.3,100.2/32.3,148.2/48.3,148.2/36.3,148.2/32.3,188.2/48.3,188.2/36.3,188.2/32.3,228.2/48.3,228.2/36.3,228.2/32.3}
\draw[fill] (20.09,43.93) circle[radius=0.33];
\draw[fill] (20.09,39.93) circle[radius=0.33];
\draw[fill] (20.06,42) circle[radius=0.33];
\draw[fill] (60.16,43.77) circle[radius=0.33];
\draw[fill] (60.16,39.77) circle[radius=0.33];
\draw[fill] (60.12,41.84) circle[radius=0.33];
\draw[fill] (100.13,43.62) circle[radius=0.33];
\draw[fill] (100.13,39.62) circle[radius=0.33];
\draw[fill] (100.1,41.69) circle[radius=0.33];
\draw[fill] (148.09,43.93) circle[radius=0.33];
\draw[fill] (148.09,39.93) circle[radius=0.33];
\draw[fill] (148.06,42) circle[radius=0.33];
\draw[fill] (188.16,43.77) circle[radius=0.33];
\draw[fill] (188.16,39.77) circle[radius=0.33];
\draw[fill] (188.13,41.84) circle[radius=0.33];
\draw[fill] (228.13,43.62) circle[radius=0.33];
\draw[fill] (228.13,39.62) circle[radius=0.33];
\draw[fill] (228.1,41.69) circle[radius=0.33];
\node[ipel] at (2.63,17.62) {$p_{1}$};
\node[ipel] at (32.03,27.02) {$p_{2}$};
\node[ipel,font=\LARGE] at (27.62,34.66) {$\}$};
\node[ipel] at (34.52,36.96) {$\geq 2$};
\node[ipel] at (42.63,17.62) {$p_{1}$};
\node[ipel] at (72.03,27.02) {$p_{2}$};
\node[ipel,font=\LARGE] at (67.12,34.94) {$\}$};
\node[ipel] at (74.02,37.24) {$\geq 1$};
\node[ipel] at (82.63,17.62) {$p_{1}$};
\node[ipel] at (112.03,27.02) {$p_{2}$};
\node[ipel,font=\LARGE] at (107.11,34.39) {$\}$};
\node[ipel] at (114.01,36.69) {$\geq 0$};
\node[ipel] at (130.63,17.62) {$p_{1}$};
\node[ipel] at (160.03,27.02) {$p_{2}$};
\node[ipel,font=\LARGE] at (155.62,34.66) {$\}$};
\node[ipel] at (162.52,36.96) {$\geq 3$};
\node[ipel] at (170.63,17.62) {$p_{1}$};
\node[ipel] at (200.03,27.02) {$p_{2}$};
\node[ipel,font=\LARGE] at (195.12,34.94) {$\}$};
\node[ipel] at (202.02,37.24) {$\geq 2$};
\node[ipel] at (210.63,17.62) {$p_{1}$};
\node[ipel] at (240.03,27.02) {$p_{2}$};
\node[ipel,font=\LARGE] at (235.11,34.39) {$\}$};
\node[ipel] at (242.01,36.69) {$\geq 1$};}
\pwdeffig{IIB11}{%
\useasboundingbox (0,0) rectangle (64.4,48.4);
\path[fill=pwSeq] (20.13,32.86)..controls(22.34,34.61)and(28.16,35.65)..(33.19,35.4)..controls(38.21,35.15)and(42.43,33.62)..(44.51,31.62)..controls(46.59,29.62)and(46.52,27.15)..(44.88,26.85)..controls(43.23,26.56)and(40,28.43)..(36.96,29.17)..controls(33.92,29.91)and(31.06,29.53)..(28.39,28.84)..controls(25.71,28.16)and(23.21,27.17)..(21.26,27.91)..controls(19.31,28.65)and(17.91,31.11)..(20.13,32.86)--cycle;
\path[fill=pwBundle] (18.87,22.87)..controls(16.2,24.2)and(16.2,24.2)..(16.87,22.2)..controls(17.53,20.2)and(18.87,16.2)..(21.53,13.53)..controls(24.2,10.87)and(28.2,9.53)..(32.2,9.53)..controls(36.2,9.53)and(40.2,10.87)..(42.87,13.53)..controls(45.53,16.2)and(46.87,20.2)..(47.53,22.2)..controls(48.2,24.2)and(48.2,24.2)..(45.53,22.87)..controls(42.87,21.53)and(37.53,18.87)..(32.2,18.87)..controls(26.87,18.87)and(21.53,21.53)..(18.87,22.87)--cycle;
\draw[ipeheavier] (16.2,24.2)..controls(24.2,36.2)and(40.2,36.2)..(48.2,24.2);
\node[pwpole] at (16.37,24.32) {};
\node[pwpole] at (48.02,24.51) {};
\node[ipel] at (43.51,6.62) {${\sf Q}_{2}$};
\node[ipel] at (30.46,37.41) {${\sf S}_2$};
\node[ipel] at (4.24,22.61) {$p_{1}$};
\node[ipel] at (52.24,22.61) {$p_{2}$};
\pwdisks{1.8}{23.06/31.06,42.42/29.91}}
\pwdeffig{IIB12}{%
\useasboundingbox (0,0) rectangle (128.4,44.52);
\path[fill=pwSeq] (100.74,31.99)..controls(102.74,31.32)and(106.14,29.82)..(107.18,28.41)..controls(108.21,27)and(106.88,25.66)..(105.94,25.16)..controls(105,24.65)and(104.46,24.97)..(102.46,25.12)..controls(100.46,25.28)and(97.01,25.28)..(95.95,26.45)..controls(94.88,27.62)and(96.22,29.98)..(97.18,31.23)..controls(98.14,32.49)and(98.74,32.65)..(100.74,31.99)--cycle;
\path[fill=pwDoor] (9.72,36.3)..controls(7.35,33.45)and(6.18,29.04)..(7.59,26.17)..controls(9.01,23.31)and(13.01,21.97)..(15.01,21.31)..controls(17.01,20.64)and(17.01,20.64)..(18.87,21.76)..controls(20.74,22.87)and(24.47,25.11)..(26.36,26.55)..controls(28.25,27.99)and(28.31,28.64)..(26.82,31.05)..controls(25.32,33.45)and(22.28,37.62)..(18.97,39.05)..controls(15.66,40.47)and(12.09,39.16)..(9.72,36.3)--cycle;
\path[fill=pwSeq] (35.39,31.98)..controls(37.39,31.31)and(40.8,29.82)..(41.83,28.4)..controls(42.87,26.99)and(41.53,25.65)..(40.59,25.15)..controls(39.66,24.64)and(39.11,24.96)..(37.11,25.11)..controls(35.11,25.27)and(31.66,25.27)..(30.6,26.44)..controls(29.54,27.62)and(30.87,29.97)..(31.83,31.23)..controls(32.8,32.48)and(33.39,32.64)..(35.39,31.98)--cycle;
\path[fill=pwBundle] (18.87,18.99)..controls(16.2,20.32)and(16.2,20.32)..(16.87,18.32)..controls(17.53,16.32)and(18.87,12.32)..(21.53,9.65)..controls(24.2,6.99)and(28.2,5.65)..(32.2,5.65)..controls(36.2,5.65)and(40.2,6.99)..(42.87,9.65)..controls(45.53,12.32)and(46.87,16.32)..(47.53,18.32)..controls(48.2,20.32)and(48.2,20.32)..(45.53,18.99)..controls(42.87,17.65)and(37.53,14.99)..(32.2,14.99)..controls(26.87,14.99)and(21.53,17.65)..(18.87,18.99)--cycle;
\draw[ipeheavier] (16.2,20.32)..controls(24.2,32.32)and(40.2,32.32)..(48.2,20.32);
\node[pwpole] at (16.37,20.44) {};
\node[pwpole] at (48.02,20.63) {};
\node[ipel] at (43.51,2.74) {${\sf Q}_{2}$};
\node[ipel] at (4.24,18.73) {$p_{1}$};
\node[ipel] at (52.24,18.73) {$p_{2}$};
\node[ipel] at (38.05,32.23) {${\sf S}$};
\pwdisks{1.8}{27.45/29.33}
\path[fill=pwDoor] (73.72,36.3)..controls(71.35,33.45)and(70.18,29.04)..(71.59,26.17)..controls(73.01,23.31)and(77.01,21.97)..(79.01,21.31)..controls(81.01,20.64)and(81.01,20.64)..(82.87,21.76)..controls(84.74,22.87)and(88.47,25.11)..(90.36,26.55)..controls(92.25,27.99)and(92.31,28.64)..(90.82,31.05)..controls(89.32,33.45)and(86.28,37.62)..(82.97,39.05)..controls(79.66,40.47)and(76.09,39.16)..(73.72,36.3)--cycle;
\path[fill=pwBundle] (82.87,18.99)..controls(80.2,20.32)and(80.2,20.32)..(80.87,18.32)..controls(81.53,16.32)and(82.87,12.32)..(85.53,9.65)..controls(88.2,6.99)and(92.2,5.65)..(96.2,5.65)..controls(100.2,5.65)and(104.2,6.99)..(106.87,9.65)..controls(109.53,12.32)and(110.87,16.32)..(111.53,18.32)..controls(112.2,20.32)and(112.2,20.32)..(109.53,18.99)..controls(106.87,17.65)and(101.53,14.99)..(96.2,14.99)..controls(90.87,14.99)and(85.53,17.65)..(82.87,18.99)--cycle;
\draw[ipeheavier] (80.2,20.32)..controls(88.2,32.32)and(104.2,32.32)..(112.2,20.32);
\node[pwpole] at (80.37,20.44) {};
\node[pwpole] at (112.02,20.63) {};
\node[ipel] at (107.51,2.74) {${\sf Q}_{2}$};
\node[ipel] at (68.24,18.73) {$p_{1}$};
\node[ipel] at (116.24,18.73) {$p_{2}$};
\pwdisks{1.8}{91.45/29.33}
\path[fill=pwLock] (44.04,24.79)..controls(46.11,37.52)and(49.75,35.84)..(51.49,34.48)..controls(53.22,33.11)and(53.06,32.06)..(52.48,31.09)..controls(51.89,30.12)and(50.89,29.24)..(44.48,24.95);
\pwdisks{1.8}{44.02/24.78}
\node[ipel] at (52.5,32.69) {${\sf H}$};
\draw[ipeheavier] (44.3,24.56)--(46.83,21.89);
\node[ipel] at (8.95,30.58) {${\sf D}^*_1$};
\node[ipel] at (73.23,30.74) {${\sf D}^*_2$};
\node[ipel] at (105.31,31.61) {${\sf S}$};}
\pwdeffig{IIB2}{%
\useasboundingbox (0,0) rectangle (112.85,49.3);
\path[fill=pwSeq] (31.94,34.89)..controls(32.72,34.84)and(33.14,34.48)..(33.81,33.74)..controls(34.47,32.99)and(35.38,31.86)..(35.34,30.82)..controls(35.31,29.79)and(34.33,28.85)..(33.43,28.89)..controls(32.54,28.94)and(31.73,29.98)..(30.98,31.06)..controls(30.24,32.15)and(29.55,33.29)..(29.78,33.98)..controls(30.01,34.68)and(31.15,34.94)..(31.94,34.89)--cycle;
\path[fill=pwSeq] (57.25,36.29)..controls(59.76,35.54)and(64.17,33.88)..(65.73,31.91)..controls(67.3,29.93)and(66,27.64)..(64.56,27.21)..controls(63.11,26.79)and(61.52,28.23)..(58.99,28.95)..controls(56.47,29.67)and(53.01,29.67)..(51.95,30.84)..controls(50.89,32.02)and(52.22,34.37)..(53.19,35.63)..controls(54.15,36.88)and(54.75,37.04)..(57.25,36.29)--cycle;
\path[fill=pwPencilFill] (35.83,29.84)..controls(37.5,31.4)and(36.82,32.88)..(38.17,34.03)..controls(39.52,35.18)and(42.89,35.99)..(45.64,36.12)..controls(48.38,36.25)and(50.51,35.7)..(49.58,33.09)..controls(48.65,30.48)and(44.68,25.82)..(40.26,24.14)..controls(35.84,22.46)and(30.98,23.76)..(28.56,24.4)..controls(26.13,25.04)and(26.15,25.02)..(28.16,25.83)..controls(30.17,26.64)and(34.17,28.28)..(35.83,29.84)--cycle;
\path[fill=pwDoorAny] (18.22,41.14)..controls(15.85,38.28)and(14.68,33.88)..(16.1,31.01)..controls(17.51,28.14)and(21.51,26.81)..(23.51,26.14)..controls(25.51,25.47)and(25.51,25.47)..(26.21,25.77)..controls(26.91,26.07)and(28.3,26.67)..(28.93,27.86)..controls(29.56,29.06)and(29.43,30.85)..(29.11,34.07)..controls(28.78,37.3)and(28.26,41.96)..(26.21,43.63)..controls(24.16,45.31)and(20.59,44)..(18.22,41.14)--cycle;
\path[fill=pwBundle] (28.7,23.82)..controls(24.7,25.15)and(24.7,25.15)..(25.37,23.15)..controls(26.04,21.15)and(27.37,17.15)..(31.37,14.49)..controls(35.37,11.82)and(42.04,10.49)..(48.04,10.49)..controls(54.04,10.49)and(59.37,11.82)..(62.7,14.49)..controls(66.04,17.15)and(67.37,21.15)..(68.04,23.15)..controls(68.7,25.15)and(68.7,25.15)..(65.37,23.82)..controls(62.04,22.49)and(55.37,19.82)..(48.04,19.82)..controls(40.7,19.82)and(32.7,22.49)..(28.7,23.82)--cycle;
\draw[ipeheavier] (24.7,25.15)..controls(32.7,37.15)and(64.7,37.15)..(68.7,25.15);
\node[pwpole] at (24.87,25.28) {};
\node[ipel] at (12.75,23.56) {$p_{1}$};
\node[ipel] at (18.67,34.22) {${\sf D}$};
\node[ipel] at (72.75,23.56) {$p_{2}$};
\node[pwpole] at (68.53,25.46) {};
\node[ipel] at (68.01,11.57) {${\sf Q}_2$};
\path[fill=pwLock] (49.19,35.32)..controls(46.58,40.79)and(46.98,43.27)..(47.98,44.38)..controls(48.98,45.5)and(50.58,45.27)..(51.47,43.84)..controls(52.37,42.4)and(52.57,39.78)..(49.45,35.71);
\pwdisks{1.8}{37.53/32.77,49.28/34.17}
\node[ipel] at (39.92,38.26) {${\sf H}$};
\node[ipel] at (39.46,25.62) {${\sf P}$};
\node[ipel] at (60.62,35.67) {${\sf S}$};
\pwdisks{1.8}{29.22/29.33}
\node[ipel] at (29.79,36.42) {${\sf S}$};}
\pwdeffig{IIC11}{%
\useasboundingbox (0,0) rectangle (64.4,49.46);
\path[fill=pwSeq] (46.4,15.82)..controls(44.2,13.34)and(38.22,10.73)..(32.9,10.48)..controls(27.58,10.23)and(22.91,12.33)..(20.82,14.74)..controls(18.72,17.15)and(19.19,19.86)..(20.93,20.06)..controls(22.67,20.26)and(25.67,17.95)..(28.9,16.82)..controls(32.12,15.68)and(35.57,15.73)..(38.36,16.96)..controls(41.15,18.19)and(43.3,20.59)..(45.16,20.62)..controls(47.02,20.65)and(48.6,18.29)..(46.4,15.82)--cycle;
\draw[ipeheavier] (48.23,24.52)..controls(40.56,8.61)and(24.02,8.75)..(16.23,24.79);
\path[fill=pwHorizFill] (18.57,25.61)..controls(16.52,24.88)and(16.6,24.88)..(19.19,24.25)..controls(21.79,23.62)and(26.89,22.36)..(31.14,22.21)..controls(35.39,22.06)and(38.78,23.02)..(41.47,23.68)..controls(44.16,24.33)and(46.14,24.68)..(47.15,24.86)..controls(48.17,25.04)and(48.22,25.04)..(47.08,25.56)..controls(45.93,26.09)and(43.58,27.14)..(40.36,27.84)..controls(37.15,28.54)and(33.07,28.89)..(28.93,28.33)..controls(24.8,27.78)and(20.62,26.33)..(18.57,25.61)--cycle;
\path[fill=pwSeq] (19.99,34.24)..controls(22.07,36.65)and(27.62,39.01)..(32.7,38.95)..controls(37.77,38.88)and(42.36,36.39)..(44.57,33.73)..controls(46.79,31.07)and(46.62,28.24)..(44.97,28.04)..controls(43.32,27.85)and(40.19,30.28)..(37.19,31.57)..controls(34.19,32.86)and(31.33,33)..(28.61,32.03)..controls(25.89,31.06)and(23.3,28.98)..(21.31,29.18)..controls(19.31,29.37)and(17.91,31.83)..(19.99,34.24)--cycle;
\draw[ipeheavier] (16.2,24.92)..controls(24.27,40.51)and(39.73,40.53)..(48.2,24.92);
\node[pwpole] at (16.37,25.05) {};
\node[pwpole] at (48.02,25.23) {};
\node[ipel] at (4.24,23.33) {$p_{1}$};
\node[ipel] at (52.24,23.33) {$p_{2}$};
\node[ipel] at (53.32,11.46) {${\sf L}$};
\path[draw=black] (52.64,17.64)--(42.62,23.49);
\filldraw[draw=black,fill=black,line width=0.4bp] (42.62,23.49)--(44.71,21.11)--(45.71,22.84)--cycle;
\node[ipel] at (27.3,2.49) {${\sf S}_2$};
\node[ipel] at (27.51,41.53) {${\sf S}_2$};
\pwdisks{1.8}{21.89/32.46,43.64/31.18,43.05/17.25,22.1/16.67}}
\pwdeffig{IIC12}{%
\useasboundingbox (0,0) rectangle (148.4,49.7);
\path[fill=pwSeq] (114.5,39.48)..controls(116.5,38.82)and(119.9,37.32)..(120.94,35.91)..controls(121.97,34.5)and(120.64,33.16)..(119.7,32.65)..controls(118.76,32.15)and(118.22,32.46)..(116.22,32.62)..controls(114.22,32.78)and(110.76,32.77)..(109.7,33.95)..controls(108.64,35.12)and(109.97,37.48)..(110.94,38.73)..controls(111.9,39.99)and(112.5,40.15)..(114.5,39.48)--cycle;
\path[fill=pwSeq] (34.5,39.48)..controls(36.5,38.82)and(39.9,37.32)..(40.94,35.91)..controls(41.97,34.5)and(40.64,33.16)..(39.7,32.65)..controls(38.76,32.15)and(38.22,32.46)..(36.22,32.62)..controls(34.22,32.78)and(30.76,32.77)..(29.7,33.95)..controls(28.64,35.12)and(29.97,37.48)..(30.94,38.73)..controls(31.9,39.99)and(32.5,40.15)..(34.5,39.48)--cycle;
\path[fill=pwDoor] (8.48,40.86)..controls(6.2,38.28)and(5.03,33.88)..(6.44,31.01)..controls(7.86,28.14)and(11.86,26.81)..(13.86,26.14)..controls(15.86,25.48)and(15.86,25.48)..(17.31,26.36)..controls(18.76,27.25)and(21.67,29.03)..(21.95,32.27)..controls(22.23,35.51)and(19.89,40.22)..(17.03,42.2)..controls(14.16,44.18)and(10.76,43.44)..(8.48,40.86)--cycle;
\path[fill=pwSeq] (46.4,15.82)..controls(44.2,13.34)and(38.22,10.73)..(32.9,10.48)..controls(27.58,10.23)and(22.91,12.33)..(20.82,14.74)..controls(18.72,17.15)and(19.19,19.86)..(20.93,20.06)..controls(22.67,20.26)and(25.67,17.95)..(28.9,16.82)..controls(32.12,15.68)and(35.57,15.73)..(38.36,16.96)..controls(41.15,18.19)and(43.3,20.59)..(45.16,20.62)..controls(47.02,20.65)and(48.6,18.29)..(46.4,15.82)--cycle;
\draw[ipeheavier] (48.23,24.52)..controls(40.56,8.61)and(24.02,8.75)..(16.23,24.79);
\path[fill=pwHorizFill] (18.57,25.61)..controls(16.52,24.88)and(16.6,24.88)..(19.19,24.25)..controls(21.79,23.62)and(26.89,22.36)..(31.14,22.21)..controls(35.39,22.06)and(38.78,23.02)..(41.47,23.68)..controls(44.16,24.33)and(46.14,24.68)..(47.15,24.86)..controls(48.17,25.04)and(48.22,25.04)..(47.08,25.56)..controls(45.93,26.09)and(43.58,27.14)..(40.36,27.84)..controls(37.15,28.54)and(33.07,28.89)..(28.93,28.33)..controls(24.8,27.78)and(20.62,26.33)..(18.57,25.61)--cycle;
\draw[ipeheavier] (16.2,24.92)..controls(24.27,40.51)and(39.73,40.53)..(48.2,24.92);
\node[pwpole] at (16.37,25.05) {};
\node[ipel] at (4.24,23.33) {$p_{1}$};
\node[ipel] at (53.32,11.46) {${\sf L}$};
\path[draw=black] (52.64,17.64)--(42.62,23.49);
\filldraw[draw=black,fill=black,line width=0.4bp] (42.62,23.49)--(44.71,21.11)--(45.71,22.84)--cycle;
\node[ipel] at (27.3,2.49) {${\sf S}_2$};
\pwdisks{1.8}{22.07/32.75}
\node[ipel] at (7.67,32.82) {${\sf D}^*_1$};
\pwdisks{1.8}{23.11/16.05,42.84/16.77}
\path[fill=pwDoor] (88.48,40.86)..controls(86.2,38.28)and(85.03,33.88)..(86.44,31.01)..controls(87.86,28.14)and(91.86,26.81)..(93.86,26.14)..controls(95.86,25.48)and(95.86,25.48)..(97.31,26.36)..controls(98.76,27.25)and(101.67,29.03)..(101.95,32.27)..controls(102.23,35.51)and(99.89,40.22)..(97.03,42.2)..controls(94.16,44.18)and(90.76,43.44)..(88.48,40.86)--cycle;
\path[fill=pwSeq] (126.4,15.82)..controls(124.2,13.34)and(118.22,10.73)..(112.9,10.48)..controls(107.58,10.23)and(102.91,12.33)..(100.82,14.74)..controls(98.72,17.15)and(99.19,19.86)..(100.93,20.06)..controls(102.67,20.26)and(105.67,17.95)..(108.9,16.82)..controls(112.12,15.68)and(115.57,15.73)..(118.36,16.96)..controls(121.15,18.19)and(123.3,20.59)..(125.16,20.62)..controls(127.02,20.65)and(128.6,18.29)..(126.4,15.82)--cycle;
\draw[ipeheavier] (128.23,24.52)..controls(120.56,8.61)and(104.02,8.75)..(96.23,24.79);
\path[fill=pwHorizFill] (98.57,25.61)..controls(96.52,24.88)and(96.6,24.88)..(99.19,24.25)..controls(101.79,23.62)and(106.89,22.36)..(111.14,22.21)..controls(115.39,22.06)and(118.78,23.02)..(121.47,23.68)..controls(124.16,24.33)and(126.14,24.68)..(127.15,24.86)..controls(128.17,25.04)and(128.22,25.04)..(127.08,25.56)..controls(125.93,26.09)and(123.58,27.14)..(120.36,27.84)..controls(117.15,28.54)and(113.07,28.89)..(108.93,28.33)..controls(104.8,27.78)and(100.62,26.33)..(98.57,25.61)--cycle;
\node[ipel] at (84.24,23.33) {$p_{1}$};
\node[ipel] at (132.24,23.33) {$p_{2}$};
\path[draw=black] (132.64,17.64)--(122.62,23.49);
\filldraw[draw=black,fill=black,line width=0.4bp] (122.62,23.49)--(124.71,21.11)--(125.71,22.84)--cycle;
\node[ipel] at (107.3,2.49) {${\sf S}_2$};
\pwdisks{1.8}{102.07/32.75,103.11/16.05,122.84/16.77}
\node[ipel] at (37.16,39.74) {${\sf S}$};
\draw[ipeheavier] (42.69,32.62)--(46.62,26.87);
\node[ipel] at (87.67,32.82) {${\sf D}^*_2$};
\path[fill=pwLock] (43.14,32.3)..controls(45.22,45.03)and(48.86,43.35)..(50.59,41.98)..controls(52.33,40.62)and(52.17,39.56)..(51.58,38.6)..controls(51,37.63)and(49.99,36.75)..(43.58,32.45);
\pwdisks{1.8}{43.09/31.89}
\node[pwpole] at (48.02,25.23) {};
\node[ipel] at (52.24,23.33) {$p_{2}$};
\node[ipel] at (53.01,35.54) {${\sf H}$};
\draw[ipeheavier] (96.2,24.92)..controls(104.27,40.51)and(119.73,40.53)..(128.2,24.92);
\node[pwpole] at (128.02,25.23) {};
\node[pwpole] at (96.37,25.05) {};
\node[ipel] at (133.32,11.46) {${\sf L}$};
\node[ipel] at (121.38,38.67) {${\sf S}$};}
\pwdeffig{IIC14}{%
\useasboundingbox (0,0) rectangle (223.39,48.97);
\path[fill=pwSeq] (32.06,38.6)..controls(35.12,38.09)and(38.52,36.6)..(39.56,35.19)..controls(40.59,33.77)and(39.26,32.44)..(38.32,31.93)..controls(37.38,31.42)and(36.84,31.74)..(34.55,31.85)..controls(32.26,31.95)and(28.24,31.85)..(26.12,32.86)..controls(24,33.87)and(23.79,36)..(25.04,37.31)..controls(26.29,38.62)and(29,39.1)..(32.06,38.6)--cycle;
\path[fill=pwDoor] (7.1,40.14)..controls(4.82,37.56)and(3.65,33.16)..(5.06,30.29)..controls(6.48,27.42)and(10.48,26.09)..(12.48,25.42)..controls(14.48,24.75)and(14.48,24.75)..(15.93,25.64)..controls(17.38,26.53)and(20.29,28.31)..(20.57,31.55)..controls(20.85,34.79)and(18.51,39.5)..(15.65,41.48)..controls(12.78,43.46)and(9.38,42.71)..(7.1,40.14)--cycle;
\path[fill=pwHorizFill] (17.19,24.88)..controls(15.14,24.16)and(15.22,24.16)..(17.81,23.53)..controls(20.41,22.9)and(25.51,21.64)..(29.76,21.49)..controls(34.01,21.34)and(37.4,22.3)..(40.09,22.95)..controls(42.78,23.61)and(44.75,23.96)..(45.77,24.14)..controls(46.79,24.31)and(46.84,24.31)..(45.7,24.84)..controls(44.55,25.37)and(42.2,26.42)..(38.98,27.12)..controls(35.77,27.82)and(31.69,28.16)..(27.55,27.61)..controls(23.42,27.06)and(19.24,25.61)..(17.19,24.88)--cycle;
\draw[ipeheavier] (14.82,24.2)..controls(22.89,39.79)and(38.35,39.81)..(46.82,24.2);
\node[ipel] at (2.86,22.61) {$p_{1}$};
\pwdisks{1.8}{20.69/32.02}
\node[ipel] at (6.29,32.1) {${\sf D}_1^*$};
\draw[ipeheavier] (41.31,31.89)--(45.24,26.15);
\path[fill=pwLock] (41.76,31.57)..controls(43.84,44.31)and(47.48,42.63)..(49.21,41.26)..controls(50.95,39.89)and(50.79,38.84)..(50.2,37.87)..controls(49.62,36.91)and(48.61,36.03)..(42.2,31.73);
\pwdisks{1.8}{41.71/31.17}
\node[ipel] at (50.86,22.61) {$p_{2}$};
\node[ipel] at (51.63,34.82) {${\sf H}$};
\path[draw=black] (9.48,16.82)--(23.17,21.61);
\filldraw[draw=black,fill=black,line width=0.4bp] (23.17,21.61)--(20.01,21.56)--(20.67,19.67)--cycle;
\path[fill=pwSeq] (28.5,9.4)..controls(25.47,10.05)and(22.09,11.59)..(21.08,13.02)..controls(20.06,14.45)and(21.41,15.76)..(22.36,16.25)..controls(23.31,16.75)and(23.85,16.42)..(26.04,16.28)..controls(28.23,16.13)and(32.07,16.15)..(34.16,15.01)..controls(36.24,13.87)and(36.56,11.56)..(35.38,10.28)..controls(34.21,9)and(31.53,8.75)..(28.5,9.4)--cycle;
\path[fill=pwDoor] (53.46,7.62)..controls(55.78,10.16)and(57.01,14.55)..(55.64,17.44)..controls(54.26,20.33)and(50.28,21.72)..(48.29,22.41)..controls(46.3,23.11)and(46.3,23.11)..(44.84,22.24)..controls(43.37,21.37)and(40.44,19.63)..(40.11,16.4)..controls(39.78,13.16)and(42.06,8.42)..(44.9,6.4)..controls(47.74,4.38)and(51.14,5.08)..(53.46,7.62)--cycle;
\draw[ipeheavier] (45.97,23.66)..controls(37.68,8.18)and(22.21,8.39)..(13.97,24.11);
\pwdisks{1.8}{39.99/15.92}
\draw[ipeheavier] (19.37,16.34)--(15.52,22.14);
\path[fill=pwLock] (18.92,16.67)..controls(18.65,3.61)and(15.53,4.78)..(13.88,6.06)..controls(12.23,7.35)and(12.05,8.74)..(12.61,10.13)..controls(13.17,11.51)and(14.45,12.89)..(18.48,16.52);
\pwdisks{1.8}{18.98/17.08}
\node[ipel] at (43.45,10.85) {${\sf D}_1^*$};
\node[pwpole] at (14.99,24.32) {};
\node[pwpole] at (46.64,24.51) {};
\node[ipel] at (27.44,39.79) {${\sf S}$};
\node[ipel] at (18.67,2.32) {${\sf H}$};
\path[fill=pwSeq] (112.06,38.6)..controls(115.12,38.09)and(118.52,36.6)..(119.56,35.19)..controls(120.59,33.77)and(119.26,32.44)..(118.32,31.93)..controls(117.38,31.42)and(116.84,31.74)..(114.55,31.85)..controls(112.26,31.95)and(108.24,31.85)..(106.12,32.86)..controls(104,33.87)and(103.79,36)..(105.04,37.31)..controls(106.29,38.62)and(109,39.1)..(112.06,38.6)--cycle;
\path[fill=pwDoor] (87.1,40.14)..controls(84.82,37.56)and(83.65,33.16)..(85.06,30.29)..controls(86.48,27.42)and(90.48,26.09)..(92.48,25.42)..controls(94.48,24.75)and(94.48,24.75)..(95.93,25.64)..controls(97.38,26.53)and(100.29,28.31)..(100.57,31.55)..controls(100.85,34.79)and(98.51,39.5)..(95.65,41.48)..controls(92.78,43.46)and(89.38,42.71)..(87.1,40.14)--cycle;
\path[fill=pwHorizFill] (97.19,24.88)..controls(95.14,24.16)and(95.22,24.16)..(97.81,23.53)..controls(100.41,22.9)and(105.51,21.64)..(109.76,21.49)..controls(114.01,21.34)and(117.4,22.3)..(120.09,22.95)..controls(122.78,23.61)and(124.75,23.96)..(125.77,24.14)..controls(126.79,24.31)and(126.84,24.31)..(125.7,24.84)..controls(124.55,25.37)and(122.2,26.42)..(118.98,27.12)..controls(115.77,27.82)and(111.69,28.16)..(107.55,27.61)..controls(103.42,27.06)and(99.24,25.61)..(97.19,24.88)--cycle;
\draw[ipeheavier] (94.82,24.2)..controls(102.89,39.79)and(118.35,39.81)..(126.82,24.2);
\node[ipel] at (82.86,22.61) {$p_{1}$};
\pwdisks{1.8}{100.69/32.02}
\node[ipel] at (86.29,32.1) {${\sf D}_2^*$};
\node[ipel] at (130.86,22.61) {$p_{2}$};
\path[draw=black] (89.48,16.82)--(103.17,21.61);
\filldraw[draw=black,fill=black,line width=0.4bp] (103.17,21.61)--(100.01,21.56)--(100.67,19.67)--cycle;
\path[fill=pwSeq] (108.5,9.4)..controls(105.47,10.05)and(102.09,11.59)..(101.08,13.02)..controls(100.06,14.45)and(101.41,15.76)..(102.36,16.25)..controls(103.31,16.75)and(103.85,16.42)..(106.04,16.28)..controls(108.23,16.13)and(112.07,16.15)..(114.16,15.01)..controls(116.24,13.87)and(116.56,11.56)..(115.38,10.28)..controls(114.21,9)and(111.53,8.75)..(108.5,9.4)--cycle;
\path[fill=pwDoor] (133.46,7.62)..controls(135.78,10.16)and(137.01,14.55)..(135.64,17.44)..controls(134.26,20.33)and(130.28,21.72)..(128.29,22.41)..controls(126.3,23.11)and(126.3,23.11)..(124.84,22.24)..controls(123.37,21.37)and(120.44,19.63)..(120.11,16.4)..controls(119.78,13.16)and(122.06,8.42)..(124.9,6.4)..controls(127.74,4.38)and(131.14,5.08)..(133.46,7.62)--cycle;
\draw[ipeheavier] (125.97,23.66)..controls(117.68,8.18)and(102.21,8.39)..(93.97,24.11);
\pwdisks{1.8}{119.99/15.92}
\node[ipel] at (123.45,10.85) {${\sf D}^*_2$};
\node[pwpole] at (94.99,24.32) {};
\node[pwpole] at (126.64,24.51) {};
\path[fill=pwSeq] (192.06,38.6)..controls(195.12,38.09)and(198.52,36.6)..(199.56,35.19)..controls(200.59,33.77)and(199.26,32.44)..(198.32,31.93)..controls(197.38,31.42)and(196.84,31.74)..(194.55,31.85)..controls(192.26,31.95)and(188.24,31.85)..(186.12,32.86)..controls(184,33.87)and(183.79,36)..(185.04,37.31)..controls(186.29,38.62)and(189,39.1)..(192.06,38.6)--cycle;
\path[fill=pwDoor] (167.1,40.14)..controls(164.82,37.56)and(163.65,33.16)..(165.06,30.29)..controls(166.48,27.42)and(170.48,26.09)..(172.48,25.42)..controls(174.48,24.75)and(174.48,24.75)..(175.93,25.64)..controls(177.38,26.53)and(180.29,28.31)..(180.57,31.55)..controls(180.85,34.79)and(178.51,39.5)..(175.65,41.48)..controls(172.78,43.46)and(169.38,42.71)..(167.1,40.14)--cycle;
\path[fill=pwHorizFill] (177.19,24.88)..controls(175.14,24.16)and(175.22,24.16)..(177.81,23.53)..controls(180.41,22.9)and(185.51,21.64)..(189.76,21.49)..controls(194.01,21.34)and(197.4,22.3)..(200.09,22.95)..controls(202.78,23.61)and(204.75,23.96)..(205.77,24.14)..controls(206.79,24.31)and(206.84,24.31)..(205.7,24.84)..controls(204.55,25.37)and(202.2,26.42)..(198.98,27.12)..controls(195.77,27.82)and(191.69,28.16)..(187.55,27.61)..controls(183.42,27.06)and(179.24,25.61)..(177.19,24.88)--cycle;
\draw[ipeheavier] (174.82,24.2)..controls(182.89,39.79)and(198.35,39.81)..(206.82,24.2);
\node[ipel] at (162.86,22.61) {$p_{1}$};
\pwdisks{1.8}{180.69/32.02}
\node[ipel] at (166.29,32.1) {${\sf D}_1^*$};
\draw[ipeheavier] (201.31,31.89)--(205.24,26.15);
\path[fill=pwLock] (201.76,31.57)..controls(203.84,44.31)and(207.48,42.63)..(209.21,41.26)..controls(210.95,39.89)and(210.79,38.84)..(210.2,37.87)..controls(209.62,36.91)and(208.61,36.03)..(202.2,31.73);
\pwdisks{1.8}{201.71/31.17}
\node[ipel] at (210.86,22.61) {$p_{2}$};
\node[ipel] at (211.63,34.82) {${\sf H}$};
\path[draw=black] (169.48,16.82)--(183.17,21.61);
\filldraw[draw=black,fill=black,line width=0.4bp] (183.17,21.61)--(180.01,21.56)--(180.67,19.67)--cycle;
\path[fill=pwSeq] (188.5,9.4)..controls(185.47,10.05)and(182.09,11.59)..(181.08,13.02)..controls(180.06,14.45)and(181.41,15.76)..(182.36,16.25)..controls(183.31,16.75)and(183.85,16.42)..(186.04,16.28)..controls(188.23,16.13)and(192.07,16.15)..(194.16,15.01)..controls(196.24,13.87)and(196.56,11.56)..(195.38,10.28)..controls(194.21,9)and(191.53,8.75)..(188.5,9.4)--cycle;
\path[fill=pwDoor] (213.46,7.62)..controls(215.78,10.16)and(217.01,14.55)..(215.64,17.44)..controls(214.26,20.33)and(210.28,21.72)..(208.29,22.41)..controls(206.3,23.11)and(206.3,23.11)..(204.84,22.24)..controls(203.37,21.37)and(200.44,19.63)..(200.11,16.4)..controls(199.78,13.16)and(202.06,8.42)..(204.9,6.4)..controls(207.74,4.38)and(211.14,5.08)..(213.46,7.62)--cycle;
\draw[ipeheavier] (205.97,23.66)..controls(197.68,8.18)and(182.21,8.39)..(173.97,24.11);
\pwdisks{1.8}{199.99/15.92}
\node[ipel] at (203.45,10.85) {${\sf D}^*_2$};
\node[pwpole] at (174.99,24.32) {};
\node[pwpole] at (206.64,24.51) {};
\node[ipel] at (160.26,11.93) {${\sf L}$};
\node[ipel] at (81.36,9.92) {${\sf L}$};
\node[ipel] at (1,9.51) {${\sf L}$};
\node[ipel] at (115.16,39.83) {${\sf S}$};
\node[ipel] at (190.24,40.77) {${\sf S}$};
\node[ipel] at (177.09,3.34) {${\sf S}$};
\node[ipel] at (96.97,3.97) {${\sf S}$};
\node[ipel] at (33.07,1.05) {${\sf S}$};}
\pwdeffig{IIC2}{%
\useasboundingbox (0,0) rectangle (152.4,49.13);
\path[fill=pwLock] (47.53,36.44)..controls(44.92,41.91)and(45.32,44.38)..(46.32,45.5)..controls(47.32,46.62)and(48.91,46.38)..(49.81,44.95)..controls(50.71,43.52)and(50.91,40.89)..(47.79,36.83);
\path[fill=pwSeq] (24.48,36.95)..controls(25.46,38.41)and(28.29,38.62)..(29.89,38.17)..controls(31.5,37.72)and(31.88,36.61)..(32.1,35.75)..controls(32.33,34.89)and(32.4,34.28)..(31.23,33.37)..controls(30.05,32.47)and(27.62,31.26)..(25.98,32.02)..controls(24.34,32.77)and(23.49,35.48)..(24.48,36.95)--cycle;
\path[fill=pwPencilFill] (28.6,31.02)..controls(31.61,32.64)and(32.76,33.69)..(33.25,34.9)..controls(33.74,36.1)and(33.57,37.45)..(34.22,38.04)..controls(34.88,38.64)and(36.36,38.47)..(38.68,38.38)..controls(41.01,38.28)and(44.18,38.26)..(45.79,37.47)..controls(47.4,36.68)and(47.45,35.12)..(46.11,34.19)..controls(44.76,33.27)and(42.03,32.97)..(36.85,31.53)..controls(31.67,30.09)and(24.05,27.5)..(20.13,26.23)..controls(16.22,24.96)and(16.03,25.01)..(18.37,26.12)..controls(20.71,27.24)and(25.59,29.41)..(28.6,31.02)--cycle;
\path[fill=pwSeq] (50.17,35.54)..controls(50.72,36.36)and(51.4,36.81)..(53.27,36.36)..controls(55.14,35.92)and(58.19,34.57)..(59.07,32.91)..controls(59.95,31.26)and(58.66,29.3)..(57.2,28.72)..controls(55.75,28.15)and(54.13,28.96)..(52.91,29.54)..controls(51.7,30.12)and(50.89,30.46)..(50.28,30.89)..controls(49.66,31.32)and(49.24,31.84)..(49.23,32.69)..controls(49.22,33.54)and(49.63,34.72)..(50.17,35.54)--cycle;
\path[fill=pwHorizFill] (19.52,25.24)..controls(16.52,24.88)and(16.6,24.88)..(19.19,24.25)..controls(21.79,23.62)and(26.89,22.36)..(31.47,21.7)..controls(36.06,21.04)and(40.13,20.98)..(44.83,21.62)..controls(49.53,22.26)and(54.87,23.59)..(57.53,24.26)..controls(60.2,24.92)and(60.2,24.92)..(58.78,25.48)..controls(57.35,26.04)and(54.5,27.15)..(50.26,27.5)..controls(46.01,27.85)and(40.36,27.43)..(34.49,26.87)..controls(28.62,26.31)and(22.53,25.59)..(19.52,25.24)--cycle;
\path[fill=pwDoorAny] (68.07,10.36)..controls(70.26,13.01)and(71.27,17.46)..(69.76,20.27)..controls(68.25,23.09)and(64.2,24.28)..(62.18,24.88)..controls(60.16,25.48)and(60.16,25.48)..(58.74,24.54)..controls(57.31,23.6)and(54.47,21.72)..(54.3,18.47)..controls(54.13,15.22)and(56.64,10.6)..(59.57,8.72)..controls(62.51,6.84)and(65.88,7.71)..(68.07,10.36)--cycle;
\path[fill=pwDoorAny] (8.48,40.86)..controls(6.2,38.28)and(5.03,33.88)..(6.44,31.01)..controls(7.86,28.14)and(11.86,26.81)..(13.86,26.14)..controls(15.86,25.48)and(15.86,25.48)..(17.31,26.36)..controls(18.76,27.25)and(21.67,29.03)..(21.95,32.27)..controls(22.23,35.51)and(19.89,40.22)..(17.03,42.2)..controls(14.16,44.18)and(10.76,43.43)..(8.48,40.86)--cycle;
\path[fill=pwSeq] (49.19,12.62)..controls(46.26,10.78)and(39.25,9.45)..(33.41,9.84)..controls(27.58,10.23)and(22.92,12.33)..(20.82,14.74)..controls(18.72,17.15)and(19.19,19.86)..(20.93,20.06)..controls(22.67,20.26)and(25.67,17.95)..(28.23,16.69)..controls(30.79,15.44)and(32.9,15.25)..(36.42,15.84)..controls(39.94,16.43)and(44.86,17.81)..(47.91,17.31)..controls(50.95,16.82)and(52.11,14.46)..(49.19,12.62)--cycle;
\draw[ipeheavier] (60.2,24.92)..controls(52.2,8.92)and(24.02,8.75)..(16.23,24.79);
\draw[ipeheavier] (16.2,24.92)..controls(24.27,40.51)and(52.2,40.92)..(60.2,24.92);
\node[pwpole] at (16.37,25.05) {};
\node[ipel] at (4.24,23.33) {$p_{1}$};
\node[ipel] at (27.3,2.49) {${\sf S}_1$};
\node[ipel] at (5.32,11.46) {${\sf L}$};
\node[pwpole] at (60.02,25.23) {};
\node[ipel] at (63.63,26.26) {$p_{2}$};
\node[ipel] at (57.89,13.63) {${\sf D}_1$};
\node[ipel] at (9.25,30.9) {${\sf D}$};
\pwdisks{1.8}{54.4/17.94}
\node[ipel] at (55.66,36.45) {${\sf S}$};
\node[ipel] at (24.56,40.31) {${\sf S}$};
\pwdisks{1.8}{21.86/31.97,34.1/36.58,47.11/35.43}
\node[ipel] at (37.85,41.21) {${\sf H}$};
\node[ipel] at (35.84,28.54) {${\sf P}$};
\path[fill=pwLock] (125.66,36.07)..controls(123.05,41.54)and(123.46,44.01)..(124.46,45.13)..controls(125.45,46.25)and(127.05,46.01)..(127.95,44.58)..controls(128.84,43.15)and(129.04,40.52)..(125.92,36.46);
\path[fill=pwSeq] (102.61,36.57)..controls(103.6,38.04)and(106.43,38.25)..(108.03,37.8)..controls(109.63,37.35)and(110.01,36.24)..(110.24,35.38)..controls(110.46,34.52)and(110.54,33.91)..(109.36,33)..controls(108.18,32.1)and(105.76,30.89)..(104.12,31.65)..controls(102.47,32.4)and(101.62,35.11)..(102.61,36.57)--cycle;
\path[fill=pwPencilFill] (106.73,30.65)..controls(109.75,32.27)and(110.9,33.32)..(111.38,34.52)..controls(111.87,35.73)and(111.7,37.08)..(112.36,37.67)..controls(113.01,38.26)and(114.49,38.1)..(116.81,38.01)..controls(119.14,37.91)and(122.31,37.89)..(123.92,37.1)..controls(125.53,36.31)and(125.58,34.75)..(124.24,33.82)..controls(122.9,32.9)and(120.17,32.6)..(114.99,31.16)..controls(109.81,29.72)and(102.18,27.13)..(98.27,25.86)..controls(94.36,24.59)and(94.16,24.64)..(96.5,25.75)..controls(98.84,26.86)and(103.72,29.04)..(106.73,30.65)--cycle;
\path[fill=pwSeq] (128.31,35.17)..controls(128.85,35.99)and(129.54,36.44)..(131.4,35.99)..controls(133.27,35.54)and(136.32,34.2)..(137.2,32.54)..controls(138.08,30.89)and(136.79,28.92)..(135.34,28.35)..controls(133.88,27.78)and(132.26,28.59)..(131.05,29.16)..controls(129.83,29.74)and(129.02,30.09)..(128.41,30.52)..controls(127.8,30.95)and(127.37,31.47)..(127.37,32.32)..controls(127.36,33.17)and(127.76,34.35)..(128.31,35.17)--cycle;
\path[fill=pwHorizFill] (97.66,24.87)..controls(94.65,24.51)and(94.74,24.51)..(97.33,23.88)..controls(99.92,23.25)and(105.02,21.99)..(109.61,21.33)..controls(114.19,20.67)and(118.26,20.61)..(122.97,21.25)..controls(127.67,21.88)and(133,23.22)..(135.67,23.88)..controls(138.33,24.55)and(138.33,24.55)..(136.91,25.11)..controls(135.49,25.67)and(132.64,26.78)..(128.39,27.13)..controls(124.14,27.48)and(118.49,27.06)..(112.62,26.5)..controls(106.75,25.93)and(100.66,25.22)..(97.66,24.87)--cycle;
\path[fill=pwDoorAny] (146.2,9.99)..controls(148.39,12.64)and(149.41,17.09)..(147.89,19.9)..controls(146.38,22.72)and(142.34,23.91)..(140.31,24.51)..controls(138.29,25.11)and(138.29,25.11)..(136.87,24.17)..controls(135.45,23.23)and(132.61,21.35)..(132.44,18.1)..controls(132.27,14.85)and(134.77,10.23)..(137.71,8.35)..controls(140.64,6.47)and(144.01,7.34)..(146.2,9.99)--cycle;
\path[fill=pwDoorAny] (86.61,40.49)..controls(84.33,37.91)and(83.16,33.51)..(84.58,30.64)..controls(85.99,27.77)and(89.99,26.44)..(91.99,25.77)..controls(93.99,25.1)and(93.99,25.1)..(95.44,25.99)..controls(96.9,26.88)and(99.8,28.66)..(100.09,31.9)..controls(100.37,35.14)and(98.03,39.85)..(95.16,41.83)..controls(92.29,43.81)and(88.9,43.06)..(86.61,40.49)--cycle;
\path[fill=pwSeq] (127.32,12.25)..controls(124.4,10.4)and(117.38,9.08)..(111.55,9.47)..controls(105.71,9.86)and(101.05,11.96)..(98.95,14.37)..controls(96.86,16.78)and(97.33,19.49)..(99.07,19.69)..controls(100.8,19.89)and(103.81,17.58)..(106.37,16.32)..controls(108.93,15.07)and(111.04,14.87)..(114.55,15.47)..controls(118.07,16.06)and(123,17.43)..(126.04,16.94)..controls(129.08,16.45)and(130.25,14.09)..(127.32,12.25)--cycle;
\draw[ipeheavier] (138.33,24.55)..controls(130.33,8.55)and(102.15,8.38)..(94.37,24.42);
\draw[ipeheavier] (94.33,24.55)..controls(102.4,40.14)and(130.33,40.55)..(138.33,24.55);
\node[pwpole] at (94.50,24.67) {};
\node[ipel] at (82.38,22.96) {$p_{1}$};
\node[ipel] at (105.43,2.12) {${\sf S}$};
\node[ipel] at (83.45,11.08) {${\sf L}$};
\node[pwpole] at (138.16,24.86) {};
\node[ipel] at (141.76,25.89) {$p_{2}$};
\node[ipel] at (136.02,13.26) {${\sf D}_2$};
\node[ipel] at (87.39,30.53) {${\sf D}$};
\pwdisks{1.8}{132.54/17.57}
\node[ipel] at (133.79,36.07) {${\sf S}$};
\node[ipel] at (102.7,39.94) {${\sf S}$};
\pwdisks{1.8}{100/31.6,112.24/36.21,125.25/35.06}
\node[ipel] at (115.98,40.84) {${\sf H}$};
\node[ipel] at (113.97,28.17) {${\sf P}$};
\pwdisks{1.8}{47.15/14.46}
\path[draw=black] (13.49,16.96)--(22.48,22.58);
\filldraw[draw=black,fill=black,line width=0.4bp] (22.48,22.58)--(19.4,21.84)--(20.46,20.14)--cycle;
\path[draw=black] (91.57,16.91)--(100.55,22.53);
\filldraw[draw=black,fill=black,line width=0.4bp] (100.55,22.53)--(97.48,21.79)--(98.54,20.09)--cycle;}
\pwdeffig{IIC3}{%
\useasboundingbox (0,0) rectangle (152.4,49.23);
\path[fill=pwLock] (28.89,13.44)..controls(31.54,7.99)and(31.15,5.51)..(30.16,4.39)..controls(29.17,3.26)and(27.58,3.49)..(26.67,4.91)..controls(25.76,6.34)and(25.54,8.96)..(28.64,13.05);
\path[fill=pwSeq] (51.95,13.1)..controls(50.97,11.63)and(48.14,11.39)..(46.54,11.83)..controls(44.93,12.27)and(44.55,13.38)..(44.31,14.24)..controls(44.08,15.1)and(44,15.71)..(45.17,16.62)..controls(46.34,17.54)and(48.76,18.76)..(50.41,18.01)..controls(52.06,17.27)and(52.93,14.57)..(51.95,13.1)--cycle;
\path[fill=pwPencilFill] (47.78,18.99)..controls(44.78,17.36)and(43.64,16.29)..(43.16,15.09)..controls(42.68,13.88)and(42.86,12.53)..(42.21,11.93)..controls(41.56,11.33)and(40.08,11.49)..(37.75,11.57)..controls(35.43,11.64)and(32.26,11.64)..(30.64,12.42)..controls(29.02,13.2)and(28.97,14.76)..(30.3,15.7)..controls(31.64,16.64)and(34.36,16.95)..(39.53,18.43)..controls(44.7,19.9)and(52.31,22.55)..(56.22,23.84)..controls(60.12,25.14)and(60.32,25.09)..(57.98,23.96)..controls(55.65,22.83)and(50.78,20.63)..(47.78,18.99)--cycle;
\path[fill=pwSeq] (26.24,14.32)..controls(25.7,13.5)and(25.02,13.04)..(23.15,13.48)..controls(21.28,13.91)and(18.22,15.24)..(17.33,16.89)..controls(16.44,18.54)and(17.71,20.51)..(19.16,21.09)..controls(20.62,21.68)and(22.24,20.88)..(23.46,20.31)..controls(24.68,19.74)and(25.49,19.4)..(26.11,18.97)..controls(26.73,18.54)and(27.15,18.03)..(27.16,17.18)..controls(27.18,16.33)and(26.78,15.15)..(26.24,14.32)--cycle;
\path[fill=pwDoorAny] (67.97,9.29)..controls(70.24,11.88)and(71.38,16.3)..(69.94,19.16)..controls(68.51,22.01)and(64.5,23.32)..(62.49,23.97)..controls(60.49,24.63)and(60.49,24.63)..(59.04,23.73)..controls(57.59,22.83)and(54.7,21.03)..(54.44,17.79)..controls(54.18,14.54)and(56.55,9.85)..(59.43,7.89)..controls(62.32,5.93)and(65.71,6.7)..(67.97,9.29)--cycle;
\draw[ipeheavier] (60.14,25.18)..controls(52.18,9.53)and(24.25,8.93)..(16.14,24.87);
\pwdisks{1.8}{54.52/18.08,42.32/13.39,29.3/14.45}
\node[ipel] at (15.09,6.04) {${\sf S}$};
\node[ipel] at (31.99,1) {${\sf H}$};
\node[ipel] at (60.08,12.23) {${\sf D}$};
\path[fill=pwLock] (47.53,36.38)..controls(44.92,41.85)and(45.32,44.32)..(46.32,45.44)..controls(47.32,46.56)and(48.91,46.33)..(49.81,44.9)..controls(50.71,43.46)and(50.91,40.84)..(47.79,36.77);
\path[fill=pwSeq] (24.48,36.89)..controls(25.46,38.35)and(28.29,38.57)..(29.89,38.12)..controls(31.5,37.67)and(31.88,36.55)..(32.1,35.69)..controls(32.33,34.83)and(32.4,34.22)..(31.23,33.32)..controls(30.05,32.41)and(27.62,31.21)..(25.98,31.96)..controls(24.34,32.71)and(23.49,35.42)..(24.48,36.89)--cycle;
\path[fill=pwPencilFill] (28.6,30.97)..controls(31.61,32.58)and(32.76,33.64)..(33.25,34.84)..controls(33.74,36.04)and(33.57,37.39)..(34.22,37.99)..controls(34.88,38.58)and(36.36,38.41)..(38.68,38.32)..controls(41.01,38.23)and(44.18,38.21)..(45.79,37.42)..controls(47.4,36.62)and(47.45,35.06)..(46.11,34.14)..controls(44.76,33.21)and(42.03,32.91)..(36.85,31.47)..controls(31.67,30.03)and(24.05,27.44)..(20.13,26.17)..controls(16.22,24.9)and(16.03,24.95)..(18.37,26.07)..controls(20.71,27.18)and(25.59,29.35)..(28.6,30.97)--cycle;
\path[fill=pwSeq] (51.54,35.36)..controls(52.3,36.09)and(52.84,36.37)..(54.41,35.93)..controls(55.99,35.49)and(58.61,34.33)..(59.28,32.76)..controls(59.95,31.2)and(58.66,29.24)..(57.2,28.66)..controls(55.75,28.09)and(54.13,28.9)..(52.91,29.48)..controls(51.7,30.06)and(50.89,30.4)..(50.28,30.83)..controls(49.66,31.27)and(49.24,31.78)..(49.52,32.62)..controls(49.8,33.47)and(50.78,34.63)..(51.54,35.36)--cycle;
\path[fill=pwHorizFill] (19.52,25.18)..controls(16.52,24.83)and(16.6,24.83)..(19.19,24.2)..controls(21.79,23.57)and(26.89,22.31)..(32.14,22.31)..controls(37.39,22.32)and(42.8,23.59)..(47.5,24.23)..controls(52.2,24.87)and(56.2,24.87)..(58.2,24.87)..controls(60.2,24.87)and(60.2,24.87)..(58.78,25.42)..controls(57.35,25.98)and(54.5,27.1)..(50.26,27.44)..controls(46.01,27.79)and(40.36,27.38)..(34.49,26.81)..controls(28.62,26.25)and(22.53,25.54)..(19.52,25.18)--cycle;
\path[fill=pwDoorAny] (8.48,40.8)..controls(6.2,38.23)and(5.03,33.82)..(6.44,30.95)..controls(7.86,28.08)and(11.86,26.75)..(13.86,26.08)..controls(15.86,25.42)and(15.86,25.42)..(17.31,26.31)..controls(18.76,27.19)and(21.67,28.97)..(21.95,32.21)..controls(22.23,35.46)and(19.89,40.16)..(17.03,42.14)..controls(14.16,44.12)and(10.76,43.38)..(8.48,40.8)--cycle;
\draw[ipeheavier] (16.2,24.87)..controls(24.27,40.46)and(52.2,40.87)..(60.2,24.87);
\node[pwpole] at (16.37,24.99) {};
\node[ipel] at (4.24,23.27) {$p_{1}$};
\node[pwpole] at (60.02,25.17) {};
\node[ipel] at (9.25,30.84) {${\sf D}$};
\node[ipel] at (24.56,40.25) {${\sf S}$};
\pwdisks{1.8}{21.86/31.91,34.1/36.53,47.11/35.37}
\node[ipel] at (37.85,41.16) {${\sf H}$};
\node[ipel] at (35.84,28.48) {${\sf P}$};
\path[draw=black] (45.3,29.28)--(54.61,40.35);
\filldraw[draw=black,fill=black,line width=0.4bp] (45.3,29.28)--(47.99,30.93)--(46.46,32.22)--cycle;
\node[ipel] at (52.41,41.31) {${\sf L}$};
\node[ipel] at (34.24,15.24) {${\sf P}$};
\node[ipel] at (59.82,31.45) {${\sf S}$};
\node[ipel] at (63.69,25.76) {$p_{2}$};
\node[ipel] at (48.83,4.2) {${\sf S}$};}
\pwdeffig{k4minus}{%
\useasboundingbox (0,0) rectangle (38.67,39.4);
\draw[ipefat] (19.7,35.7)--(3.7,19.7)--(19.7,3.7);
\draw[ipefat] (19.7,3.7)--(35.7,19.7)--(19.7,35.7);
\draw[ipefat] (19.7,35.7)--(19.7,3.7);
\fill[nonzero rule] (19.7,35.8) circle[radius=1.8] (19.7,35.7) circle[radius=3] (19.7,3.7) circle[radius=3] (3.7,19.7) circle[radius=3];
\path[fill=black] (32.81,22.89)--(32.81,16.59)--(38.47,16.59)--(38.47,22.89)--cycle;}
\pwdeffig{link1}{%
\useasboundingbox (0,0) rectangle (34.68,13.4);
\path[fill=pwLateral] (1.48,6.7)..controls(12.15,14.7)and(22.82,14.7)..(33.48,6.7);
\path[fill=pwLateral] (1.48,6.7)..controls(12.15,-1.3)and(22.82,-1.3)..(33.48,6.7);
\fill[white] (2.5,6.86) circle[radius=1.5];\fill (2.5,6.86) circle[radius=1.8] (2.5,6.86) circle[radius=1.2];
\fill[white] (32.18,6.81) circle[radius=1.5];\fill (32.18,6.81) circle[radius=1.8] (32.18,6.81) circle[radius=1.2];}
\pwdeffig{lroot1}{%
\useasboundingbox (0,0) rectangle (39.53,39.4);
\draw[ipefat] (3.7,19.43)--(35.57,35.7)--(35.83,3.7)--(3.7,19.43);
\pwdisks{3}{35.57/35.7,35.83/3.7,3.7/19.44}}
\pwdeffig{lroot2}{%
\useasboundingbox (0,0) rectangle (39.4,39.4);
\draw[ipefat] (35.7,35.7)--(3.7,19.7)--(35.7,19.7);
\draw[ipefat] (3.7,19.7)--(35.7,3.7);
\pwdisks{3}{35.7/35.7,35.7/19.7,35.7/3.7,3.7/19.7,19.7/27.7,19.7/19.7,19.7/11.7}}
\pwdeffig{myW}{%
\useasboundingbox (0,0) rectangle (207.15,46.35);
\path[fill=pwBundle] (67.61,34.7)..controls(66.79,32.56)and(66.62,29.17)..(66.99,26.28)..controls(67.35,23.38)and(68.24,20.97)..(69.24,19.26)..controls(70.23,17.56)and(71.32,16.56)..(72.63,16.93)..controls(73.94,17.31)and(75.46,19.05)..(76.18,22.05)..controls(76.89,25.04)and(76.8,29.28)..(76.88,31.87)..controls(76.96,34.47)and(77.23,35.43)..(76.33,36.28)..controls(75.44,37.13)and(73.4,37.87)..(71.64,37.79)..controls(69.89,37.72)and(68.42,36.83)..(67.61,34.7)--cycle;
\path[fill=pwBundle] (19.87,34.35)..controls(19.06,32.21)and(18.89,28.83)..(19.25,25.93)..controls(19.62,23.03)and(20.51,20.62)..(21.5,18.92)..controls(22.5,17.21)and(23.59,16.21)..(24.9,16.59)..controls(26.21,16.96)and(27.73,18.71)..(28.44,21.7)..controls(29.16,24.69)and(29.06,28.93)..(29.15,31.53)..controls(29.23,34.13)and(29.49,35.09)..(28.6,35.93)..controls(27.71,36.78)and(25.66,37.52)..(23.91,37.45)..controls(22.15,37.38)and(20.69,36.49)..(19.87,34.35)--cycle;
\draw[ipeheavier] (32.07,39.47)--(24.08,35.45)--(16.07,39.44);
\draw[ipeheavier] (32.07,39.47)--(24.09,31.45)--(16.07,39.44);
\draw[ipeheavier] (32.07,39.47)--(24.11,19.45)--(16.07,39.44);
\pwdisks{1.8}{24.11/19.35,24.09/31.35,24.08/35.35}
\draw[fill] (24.21,23.72) circle[radius=0.33];
\draw[fill] (24.2,27.72) circle[radius=0.33];
\draw[fill] (24.24,25.65) circle[radius=0.33];
\draw[ipeheavier] (31.96,39.6)--(15.96,39.57);
\node[pwpole] at (16.14,39.52) {};
\node[pwpole] at (32.14,39.55) {};
\draw[ipeheavier] (80.07,39.55)--(72.09,31.53)--(64.07,39.52);
\draw[ipeheavier] (80.07,39.55)--(72.08,35.53)--(64.07,39.52);
\pwdisks{1.8}{72.11/19.42,72.09/31.42,72.08/35.42}
\draw[fill] (72.21,23.8) circle[radius=0.33];
\draw[fill] (72.2,27.8) circle[radius=0.33];
\draw[fill] (72.24,25.73) circle[radius=0.33];
\draw[ipeheavier] (80.07,39.55)--(72.11,19.53)--(64.07,39.52);
\node[pwpole] at (80.14,39.63) {};
\node[pwpole] at (64.14,39.60) {};
\node[ipel] at (51.91,37.17) {$p_{1}$};
\node[ipel] at (3.55,37.46) {$p_{1}$};
\node[ipel] at (36.1,38.4) {$p_2$};
\node[ipel] at (84.13,38.59) {$p_2$};
\node[ipel,font=\LARGE] at (29.82,22.86) {$\}$};
\node[ipel,font=\LARGE] at (78.05,22.39) {$\}$};
\node[ipel] at (36.81,24.95) {$\geq 1$};
\node[ipel] at (85.76,24.79) {$\geq 2$};
\path[fill=pwBundle] (172.5,35.27)..controls(171.68,33.13)and(171.52,29.75)..(171.88,26.85)..controls(172.24,23.95)and(173.14,21.54)..(174.13,19.84)..controls(175.12,18.13)and(176.22,17.13)..(177.52,17.51)..controls(178.83,17.88)and(180.36,19.63)..(181.07,22.62)..controls(181.78,25.61)and(181.69,29.85)..(181.77,32.45)..controls(181.86,35.05)and(182.12,36.01)..(181.23,36.85)..controls(180.33,37.7)and(178.29,38.44)..(176.53,38.37)..controls(174.78,38.29)and(173.31,37.41)..(172.5,35.27)--cycle;
\path[fill=pwBundle] (124.76,34.93)..controls(123.95,32.79)and(123.78,29.4)..(124.15,26.51)..controls(124.51,23.61)and(125.4,21.2)..(126.4,19.49)..controls(127.39,17.79)and(128.48,16.79)..(129.79,17.16)..controls(131.1,17.54)and(132.62,19.28)..(133.34,22.28)..controls(134.05,25.27)and(133.95,29.51)..(134.04,32.1)..controls(134.12,34.7)and(134.38,35.66)..(133.49,36.51)..controls(132.6,37.36)and(130.55,38.1)..(128.8,38.02)..controls(127.04,37.95)and(125.58,37.06)..(124.76,34.93)--cycle;
\draw[ipeheavier] (136.97,40.04)--(128.97,36.02)--(120.97,40.01);
\draw[ipeheavier] (136.97,40.04)--(128.98,32.02)--(120.97,40.01);
\draw[ipeheavier] (136.97,40.04)--(129,20.02)--(120.97,40.01);
\pwdisks{1.8}{128.98/31.92,128.97/35.92}
\draw[fill] (129.1,24.29) circle[radius=0.33];
\draw[fill] (129.09,28.29) circle[radius=0.33];
\draw[fill] (129.13,26.22) circle[radius=0.33];
\draw[ipeheavier] (136.85,40.17)--(120.85,40.14);
\draw[ipeheavier] (184.97,40.12)--(176.98,32.1)--(168.97,40.09);
\draw[ipeheavier] (184.97,40.12)--(176.97,36.1)--(168.97,40.09);
\pwdisks{1.8}{176.98/31.99,176.97/35.99}
\draw[fill] (177.1,24.37) circle[radius=0.33];
\draw[fill] (177.09,28.37) circle[radius=0.33];
\draw[fill] (177.13,26.3) circle[radius=0.33];
\draw[ipeheavier] (184.97,40.12)--(177,20.1)--(168.97,40.09);
\node[ipel] at (156.8,37.74) {$p_{1}$};
\node[ipel] at (108.44,38.04) {$p_{1}$};
\node[ipel] at (140.99,38.98) {$p_2$};
\node[ipel] at (189.02,39.17) {$p_2$};
\node[ipel,font=\LARGE] at (134.71,23.44) {$\}$};
\node[ipel,font=\LARGE] at (182.95,22.96) {$\}$};
\node[ipel] at (141.7,25.53) {$\geq 0$};
\node[ipel] at (190.65,25.37) {$\geq 1$};
\pwdisks{1.8}{177/19.99,129/19.92}
\path[fill=pwCat] (177.2,13.35)--(180.02,4.86)--(176.77,0.98)--(173.81,5.34)--cycle;
\path[fill=pwCat] (129.12,12.87)--(131.94,4.38)--(128.69,0.5)--(125.73,4.87)--cycle;
\draw[ipeheavier] (120.5,40.67)--(128.86,13.18);
\draw[ipeheavier] (128.86,13.18)--(137.62,40.51);
\draw[ipeheavier] (168.47,40.23)--(176.83,12.74);
\draw[ipeheavier] (176.83,12.74)--(185.59,40.07);
\pwdisks{1.8}{129.08/13.07}
\pwdisks{1.8}{177.08/13.14}
\node[pwpole] at (121.04,40.09) {};
\node[pwpole] at (137.04,40.12) {};
\node[pwpole] at (169.04,40.17) {};
\node[pwpole] at (185.04,40.20) {};
\node[ipel] at (132.91,2.94) {${\sf R}_{1}$};
\node[ipel] at (181.07,2.49) {${\sf R}_{1}$};}
\pwdeffig{myWpic}{%
\useasboundingbox (0,0) rectangle (22.55,15.1);
\path[fill=pwBundle] (4.7,11)..controls(3.39,12.11)and(3.23,11.93)..(3.31,9.94)..controls(3.39,7.94)and(3.72,4.14)..(5.64,2.26)..controls(7.56,0.39)and(11.09,0.44)..(13.51,0.86)..controls(15.93,1.27)and(17.25,2.05)..(18.07,4.01)..controls(18.89,5.97)and(19.22,9.11)..(19.37,10.67)..controls(19.52,12.23)and(19.5,12.21)..(18.07,11.01)..controls(16.64,9.82)and(13.79,7.46)..(11.13,7.48)..controls(8.48,7.49)and(6.01,9.89)..(4.7,11)--cycle;
\path[draw,ipefat,fill=white] (17.1,11.9)..controls(17.1,10.74)and(18.08,9.81)..(19.28,9.81)..controls(20.48,9.81)and(21.45,10.75)..(21.45,11.91)..controls(21.45,13.06)and(20.47,14)..(19.27,14)..controls(18.07,14)and(17.1,13.06)..(17.1,11.9)--cycle;
\path[draw,ipefat,fill=white] (1.1,11.87)..controls(1.1,10.71)and(2.08,9.78)..(3.28,9.78)..controls(4.48,9.78)and(5.45,10.72)..(5.45,11.88)..controls(5.45,13.03)and(4.47,13.97)..(3.27,13.97)..controls(2.07,13.97)and(1.1,13.03)..(1.1,11.87)--cycle;}
\pwdeffig{pencil2}{%
\useasboundingbox (0,0) rectangle (29,17);
\path[fill=pwPencilFill] (2.5,14.5)--(26.5,14.5)--(14.5,2.5)--cycle;
\pwdisks{1.8}{2.5/14.5}
\fill[white] (14.5,2.5) circle[radius=1.5];\fill (14.5,2.5) circle[radius=1.8] (14.5,2.5) circle[radius=1.2];
\fill[white] (26.5,14.5) circle[radius=1.5];\fill (26.5,14.5) circle[radius=1.8] (26.5,14.5) circle[radius=1.2];}
\pwdeffig{pro_1_sim}{%
\useasboundingbox (0,0) rectangle (378.27,125.77);
\draw (305,83.22)..controls(307.67,85.89)and(310.33,85.89)..(313,83.22);
\path[fill=ipelightblue] (51.67,25.22)..controls(47.67,23.22)and(46.33,15.22)..(43.67,12.55)..controls(41,9.89)and(37,12.55)..(37.67,17.89)..controls(38.33,23.22)and(43.67,31.22)..(52.33,33.89)..controls(61,36.55)and(73,33.89)..(79,29.22)..controls(85,24.55)and(85,17.89)..(85,14.55)..controls(85,11.22)and(85,11.22)..(82.33,11.22)..controls(79.67,11.22)and(74.33,11.22)..(71.67,11.22)..controls(69,11.22)and(69,11.22)..(69,12.55)..controls(69,13.89)and(69,16.55)..(65.67,19.89)..controls(62.33,23.22)and(55.67,27.22)..(51.67,25.22)--cycle;
\path[fill=ipelightblue] (15,79.22)..controls(9,79.22)and(9,79.22)..(9,81.69)..controls(9,84.15)and(9,89.09)..(15.67,92.42)..controls(22.33,95.75)and(35.67,97.49)..(47.67,97.02)..controls(59.67,96.55)and(70.33,93.89)..(76.33,90.55)..controls(82.33,87.22)and(83.67,83.22)..(84.33,81.22)..controls(85,79.22)and(85,79.22)..(82.33,79.22)..controls(79.67,79.22)and(74.33,79.22)..(71.67,79.22)..controls(69,79.22)and(69,79.22)..(69,81.22)..controls(69,83.22)and(69,87.22)..(64.33,89.89)..controls(59.67,92.55)and(50.33,93.89)..(46.33,91.89)..controls(42.33,89.89)and(43.67,84.55)..(44.33,81.89)..controls(45,79.22)and(45,79.22)..(45,79.22)..controls(45,79.22)and(45,79.22)..(39,79.22)..controls(33,79.22)and(21,79.22)..(15,79.22)--cycle;
\path[fill=ipeblue,fill opacity=0.3] (285,11.22)..controls(285,11.22)and(285,11.22)..(294.33,11.22)..controls(303.67,11.22)and(322.33,11.22)..(331.67,11.22)..controls(341,11.22)and(341,11.22)..(341,11.22)..controls(341,11.22)and(341,11.22)..(340.33,13.89)..controls(339.67,16.55)and(338.33,21.89)..(321,31.22)..controls(303.67,40.55)and(270.33,53.89)..(243.67,56.55)..controls(217,59.22)and(197,51.22)..(182.33,42.55)..controls(167.67,33.89)and(158.33,24.55)..(153.67,19.22)..controls(149,13.89)and(149,12.55)..(149.67,11.89)..controls(150.33,11.22)and(151.67,11.22)..(161,15.89)..controls(170.33,20.55)and(187.67,29.89)..(208.33,35.55)..controls(229,41.22)and(253,43.22)..(285,11.22) (285,11.22);
\path[fill=ipeblue,fill opacity=0.3] (285,79.22)..controls(285,79.22)and(285,79.22)..(294.33,79.22)..controls(303.67,79.22)and(322.33,79.22)..(331.67,79.22)..controls(341,79.22)and(341,79.22)..(341,79.22)..controls(341,79.22)and(341,79.22)..(340.33,81.89)..controls(339.67,84.55)and(338.33,89.89)..(321,99.22)..controls(303.67,108.55)and(270.33,121.89)..(243.67,124.55)..controls(217,127.22)and(197,119.22)..(182.33,110.55)..controls(167.67,101.89)and(158.33,92.55)..(153.67,87.22)..controls(149,81.89)and(149,80.55)..(149.67,79.89)..controls(150.33,79.22)and(151.67,79.22)..(161,83.89)..controls(170.33,88.55)and(187.67,97.89)..(208.33,103.55)..controls(229,109.22)and(253,111.22)..(285,79.22) (285,79.22);
\draw (41,15.22)..controls(43.67,17.89)and(46.33,17.89)..(49,15.22);
\draw (41,15.22)..controls(46.33,20.55)and(51.67,20.55)..(57,15.22);
\draw (41,15.22)..controls(49,23.22)and(57,23.22)..(65,15.22);
\fill[white] (49,15.22) circle[radius=1.5];\fill (49,15.22) circle[radius=1.8] (49,15.22) circle[radius=1.2];
\fill[white] (57,15.22) circle[radius=1.5];\fill (57,15.22) circle[radius=1.8] (57,15.22) circle[radius=1.2];
\fill[white] (65,15.22) circle[radius=1.5];\fill (65,15.22) circle[radius=1.8] (65,15.22) circle[radius=1.2];
\draw (89,15.22)..controls(91.67,17.89)and(94.33,17.89)..(97,15.22);
\draw (89,15.22)..controls(94.33,20.55)and(99.67,20.55)..(105,15.22);
\draw (89,15.22)..controls(97,23.22)and(105,23.22)..(113,15.22);
\fill[white] (97,15.22) circle[radius=1.5];\fill (97,15.22) circle[radius=1.8] (97,15.22) circle[radius=1.2];
\fill[white] (105,15.22) circle[radius=1.5];\fill (105,15.22) circle[radius=1.8] (105,15.22) circle[radius=1.2];
\fill[white] (113,15.22) circle[radius=1.5];\fill (113,15.22) circle[radius=1.8] (113,15.22) circle[radius=1.2];
\draw (185,15.22)..controls(187.67,17.89)and(190.33,17.89)..(193,15.22);
\draw (185,15.22)..controls(190.33,20.55)and(195.67,20.55)..(201,15.22);
\draw (185,15.22)..controls(193,23.22)and(201,23.22)..(209,15.22);
\fill[white] (193,15.22) circle[radius=1.5];\fill (193,15.22) circle[radius=1.8] (193,15.22) circle[radius=1.2];
\fill[white] (201,15.22) circle[radius=1.5];\fill (201,15.22) circle[radius=1.8] (201,15.22) circle[radius=1.2];
\fill[white] (209,15.22) circle[radius=1.5];\fill (209,15.22) circle[radius=1.8] (209,15.22) circle[radius=1.2];
\node[ipel,font=\small] at (89,3.22) {$v_{s}$};
\node[ipel,font=\small] at (185,3.22) {$v_{\ell}$};
\path[draw=ipeseagreen] (345,15.22)--(357,15.22);
\path[draw=ipeseagreen] (357,15.22)..controls(359.67,20.55)and(363.67,20.55)..(369,15.22);
\path[draw=ipeseagreen] (369,15.22)..controls(363.67,25.89)and(355.67,25.89)..(345,15.22);
\path[draw=ipeseagreen] (357,15.22)..controls(274.33,89.89)and(206.33,89.89)..(153,15.22);
\path[draw=ipeseagreen] (345,15.22)..controls(278.33,81.89)and(214.33,81.89)..(153,15.22);
\fill[ipeseagreen] (369,15.22) circle[radius=1.5];\fill[ipeseagreen] (369,15.22) circle[radius=1.8] (369,15.22) circle[radius=1.2];
\fill[ipeseagreen] (357,15.22) circle[radius=1.5];\fill[ipeseagreen] (357,15.22) circle[radius=1.8] (357,15.22) circle[radius=1.2];
\fill[ipeseagreen] (345,15.22) circle[radius=1.5];\fill[ipeseagreen] (345,15.22) circle[radius=1.8] (345,15.22) circle[radius=1.2];
\draw (41,83.22)..controls(43.67,85.89)and(46.33,85.89)..(49,83.22);
\draw (41,83.22)..controls(46.33,88.55)and(51.67,88.55)..(57,83.22);
\draw (41,83.22)..controls(49,91.22)and(57,91.22)..(65,83.22);
\fill[white] (49,83.22) circle[radius=1.5];\fill (49,83.22) circle[radius=1.8] (49,83.22) circle[radius=1.2];
\fill[white] (57,83.22) circle[radius=1.5];\fill (57,83.22) circle[radius=1.8] (57,83.22) circle[radius=1.2];
\fill[white] (65,83.22) circle[radius=1.5];\fill (65,83.22) circle[radius=1.8] (65,83.22) circle[radius=1.2];
\draw (89,83.22)..controls(91.67,85.89)and(94.33,85.89)..(97,83.22);
\draw (89,83.22)..controls(94.33,88.55)and(99.67,88.55)..(105,83.22);
\draw (89,83.22)..controls(97,91.22)and(105,91.22)..(113,83.22);
\fill[white] (97,83.22) circle[radius=1.5];\fill (97,83.22) circle[radius=1.8] (97,83.22) circle[radius=1.2];
\fill[white] (105,83.22) circle[radius=1.5];\fill (105,83.22) circle[radius=1.8] (105,83.22) circle[radius=1.2];
\fill[white] (113,83.22) circle[radius=1.5];\fill (113,83.22) circle[radius=1.8] (113,83.22) circle[radius=1.2];
\draw (185,83.22)..controls(187.67,85.89)and(190.33,85.89)..(193,83.22);
\draw (185,83.22)..controls(190.33,88.55)and(195.67,88.55)..(201,83.22);
\draw (185,83.22)..controls(193,91.22)and(201,91.22)..(209,83.22);
\fill[white] (193,83.22) circle[radius=1.5];\fill (193,83.22) circle[radius=1.8] (193,83.22) circle[radius=1.2];
\fill[white] (201,83.22) circle[radius=1.5];\fill (201,83.22) circle[radius=1.8] (201,83.22) circle[radius=1.2];
\fill[white] (209,83.22) circle[radius=1.5];\fill (209,83.22) circle[radius=1.8] (209,83.22) circle[radius=1.2];
\node[ipel,font=\small] at (89,71.22) {$v_{s}$};
\node[ipel,font=\small] at (185,71.22) {$v_{\ell}$};
\node[ipel,font=\small] at (369,3.22) {$q_2$};
\node[ipel,font=\small] at (357,3.22) {$p_2$};
\node[ipel,font=\small] at (345,3.22) {$z_2$};
\path[draw=ipeseagreen] (29,15.22)..controls(32.91,20.61)and(36.91,20.61)..(41,15.22);
\path[draw=ipeseagreen] (5,15.22)..controls(9.25,19.74)and(13.23,19.88)..(16.94,15.67);
\path[draw=ipeseagreen] (17,15.22)--(29,15.22);
\path[draw=ipeseagreen] (41,15.22)..controls(35.67,25.89)and(27.67,25.89)..(17,15.22);
\fill[ipeseagreen] (29,15.22) circle[radius=1.5];\fill[ipeseagreen] (29,15.22) circle[radius=1.8] (29,15.22) circle[radius=1.2];
\fill[ipeseagreen] (17,15.22) circle[radius=1.5];\fill[ipeseagreen] (17,15.22) circle[radius=1.8] (17,15.22) circle[radius=1.2];
\fill[ipeseagreen] (5,15.22) circle[radius=1.5];\fill[ipeseagreen] (5,15.22) circle[radius=1.8] (5,15.22) circle[radius=1.2];
\path[draw=ipeseagreen] (5,15.22)..controls(13.31,26.37)and(21.31,26.37)..(29,15.22);
\node[ipel,font=\small] at (25,3.22) {$z_1$};
\node[ipel,font=\small] at (13,3.22) {$p_1$};
\node[ipel,font=\small] at (1,3.22) {$q_1$};
\node[ipel,font=\small] at (41,3.22) {$v_{f}$};
\node[ipel,font=\footnotesize] at (165,83.22) {$\ldots$};
\node[ipel,font=\footnotesize] at (139.05,82.99) {$\ldots$};
\node[ipel,font=\footnotesize] at (117,83.22) {$\ldots$};
\node[ipel,font=\footnotesize] at (139.05,14.99) {$\ldots$};
\node[ipel,font=\footnotesize] at (117,15.22) {$\ldots$};
\draw (153,83.22)..controls(206.33,133.89)and(259.67,133.89)..(313,83.22);
\draw (133,83.22)..controls(167.67,112.55)and(198.33,112.55)..(225,83.22);
\pwdisks{1.8}{289/83.22,289/83.22}
\draw (289,83.22)..controls(291.67,85.89)and(294.33,85.89)..(297,83.22);
\fill[white] (297,83.22) circle[radius=1.5];\fill (297,83.22) circle[radius=1.8] (297,83.22) circle[radius=1.2];
\pwdisks{1.8}{313/83.22,313/83.22}
\draw (313,83.22)..controls(315.67,85.89)and(318.33,85.89)..(321,83.22);
\draw (313,83.22)..controls(318.33,88.55)and(323.67,88.55)..(329,83.22);
\fill[white] (321,83.22) circle[radius=1.5];\fill (321,83.22) circle[radius=1.8] (321,83.22) circle[radius=1.2];
\fill[white] (329,83.22) circle[radius=1.5];\fill (329,83.22) circle[radius=1.8] (329,83.22) circle[radius=1.2];
\draw (313,83.22)..controls(321,91.22)and(329,91.22)..(337,83.22);
\fill[white] (337,83.22) circle[radius=1.5];\fill (337,83.22) circle[radius=1.8] (337,83.22) circle[radius=1.2];
\path[fill=ipepurple,fill opacity=0.3] (221,79.22)..controls(277,79.22)and(277,79.22)..(277,79.22)..controls(277,79.22)and(277,79.22)..(277,80.55)..controls(277,81.89)and(277,84.55)..(275,86.55)..controls(273,88.55)and(269,89.89)..(261.67,92.55)..controls(254.33,95.22)and(243.67,99.22)..(228.33,103.22)..controls(213,107.22)and(193,111.22)..(175.67,108.55)..controls(158.33,105.89)and(143.67,96.55)..(136.33,90.55)..controls(129,84.55)and(129,81.89)..(129.67,80.55)..controls(130.33,79.22)and(131.67,79.22)..(138.33,83.89)..controls(145,88.55)and(157,97.89)..(169.67,100.55)..controls(182.33,103.22)and(195.67,99.22)..(204.33,94.55)..controls(213,89.89)and(217,84.55)..(219,81.89)..controls(221,79.22)and(221,79.22)..(221,79.22);
\path[fill=ipepurple,fill opacity=0.3] (221,11.22)..controls(277,11.22)and(277,11.22)..(277,11.22)..controls(277,11.22)and(277,11.22)..(277,12.55)..controls(277,13.89)and(277,16.55)..(275,18.55)..controls(273,20.55)and(269,21.89)..(261.67,24.55)..controls(254.33,27.22)and(243.67,31.22)..(228.33,35.22)..controls(213,39.22)and(193,43.22)..(175.67,40.55)..controls(158.33,37.89)and(143.67,28.55)..(136.33,22.55)..controls(129,16.55)and(129,13.89)..(129.67,12.55)..controls(130.33,11.22)and(131.67,11.22)..(138.33,15.89)..controls(145,20.55)and(157,29.89)..(169.67,32.55)..controls(182.33,35.22)and(195.67,31.22)..(204.33,26.55)..controls(213,21.89)and(217,16.55)..(219,13.89)..controls(221,11.22)and(221,11.22)..(221,11.22);
\pwdisks{1.8}{225/15.22,225/15.22}
\draw (225,15.22)..controls(227.67,17.89)and(230.33,17.89)..(233,15.22);
\draw (225,15.22)..controls(230.33,20.55)and(235.67,20.55)..(241,15.22);
\draw (225,15.22)..controls(233,23.22)and(241,23.22)..(249,15.22);
\fill[white] (233,15.22) circle[radius=1.5];\fill (233,15.22) circle[radius=1.8] (233,15.22) circle[radius=1.2];
\fill[white] (241,15.22) circle[radius=1.5];\fill (241,15.22) circle[radius=1.8] (241,15.22) circle[radius=1.2];
\fill[white] (249,15.22) circle[radius=1.5];\fill (249,15.22) circle[radius=1.8] (249,15.22) circle[radius=1.2];
\pwdisks{1.8}{249/15.22,249/15.22}
\draw (249,15.22)..controls(251.67,17.89)and(254.33,17.89)..(257,15.22);
\draw (249,15.22)..controls(254.33,20.55)and(259.67,20.55)..(265,15.22);
\draw (249,15.22)..controls(257,23.22)and(265,23.22)..(273,15.22);
\fill[white] (257,15.22) circle[radius=1.5];\fill (257,15.22) circle[radius=1.8] (257,15.22) circle[radius=1.2];
\fill[white] (265,15.22) circle[radius=1.5];\fill (265,15.22) circle[radius=1.8] (265,15.22) circle[radius=1.2];
\fill[white] (273,15.22) circle[radius=1.5];\fill (273,15.22) circle[radius=1.8] (273,15.22) circle[radius=1.2];
\draw (153,15.22)..controls(206.33,65.89)and(259.67,65.89)..(313,15.22);
\draw (133,15.22)..controls(167.67,44.55)and(198.33,44.55)..(225,15.22);
\node[ipel,font=\small] at (221,95.22) {$H_{w_1}$};
\node[ipel,font=\small] at (129,71.22) {$w_1$};
\node[ipel,font=\small] at (149,71.22) {$w_2$};
\node[ipel,font=\small] at (129,3.22) {$w_1$};
\node[ipel,font=\small] at (149,3.22) {$w_2$};
\node[ipel,font=\small] at (221,27.22) {$H_{w_1}$};
\node[ipel,font=\small] at (277,95.22) {$H_{w_2}$};
\node[ipel,font=\small] at (273,31.22) {$H_{w_2}$};
\pwdisks[ipeblue]{1.8}{41/15.22,89/15.22,185/15.22,89/15.22,185/15.22,153/15.22,153/15.22,133/15.22,133/15.22,41/83.22,89/83.22,185/83.22,89/83.22,185/83.22,133/83.22,133/83.22,153/83.22,153/83.22,41/15.22}
\fill[ipeseagreen] (41,15.22) circle[radius=1.5];\fill[ipeblue] (41,15.22) circle[radius=1.8] (41,15.22) circle[radius=1.2];
\pwdisks[ipeblue]{1.8}{41/15.22}
\node[ipel,font=\footnotesize,text=ipeblue] at (165,15.22) {$\ldots$};
\node[ipel,font=\small] at (21,87.22) {$H_{v_{f}}$};
\node[ipel,font=\small] at (69,19.22) {$H_{v_{f}}$};
\pwdisks{1.8}{225/83.22,225/83.22}
\draw (225,83.22)..controls(227.67,85.89)and(230.33,85.89)..(233,83.22);
\draw (225,83.22)..controls(230.33,88.55)and(235.67,88.55)..(241,83.22);
\draw (225,83.22)..controls(233,91.22)and(241,91.22)..(249,83.22);
\fill[white] (233,83.22) circle[radius=1.5];\fill (233,83.22) circle[radius=1.8] (233,83.22) circle[radius=1.2];
\fill[white] (241,83.22) circle[radius=1.5];\fill (241,83.22) circle[radius=1.8] (241,83.22) circle[radius=1.2];
\fill[white] (249,83.22) circle[radius=1.5];\fill (249,83.22) circle[radius=1.8] (249,83.22) circle[radius=1.2];
\pwdisks{1.8}{249/83.22,249/83.22}
\draw (249,83.22)..controls(251.67,85.89)and(254.33,85.89)..(257,83.22);
\draw (249,83.22)..controls(254.33,88.55)and(259.67,88.55)..(265,83.22);
\draw (249,83.22)..controls(257,91.22)and(265,91.22)..(273,83.22);
\fill[white] (257,83.22) circle[radius=1.5];\fill (257,83.22) circle[radius=1.8] (257,83.22) circle[radius=1.2];
\fill[white] (265,83.22) circle[radius=1.5];\fill (265,83.22) circle[radius=1.8] (265,83.22) circle[radius=1.2];
\fill[white] (273,83.22) circle[radius=1.5];\fill (273,83.22) circle[radius=1.8] (273,83.22) circle[radius=1.2];
\node[ipel,font=\small] at (41,71.22) {$v_{f}$};
\pwdisks{1.8}{305/83.22,305/83.22}
\draw (289,83.22)..controls(294.33,88.55)and(299.67,88.55)..(305,83.22);
\draw (305,15.22)..controls(307.67,17.89)and(310.33,17.89)..(313,15.22);
\pwdisks{1.8}{289/15.22,289/15.22}
\draw (289,15.22)..controls(291.67,17.89)and(294.33,17.89)..(297,15.22);
\fill[white] (297,15.22) circle[radius=1.5];\fill (297,15.22) circle[radius=1.8] (297,15.22) circle[radius=1.2];
\pwdisks{1.8}{313/15.22,313/15.22}
\draw (313,15.22)..controls(315.67,17.89)and(318.33,17.89)..(321,15.22);
\draw (313,15.22)..controls(318.33,20.55)and(323.67,20.55)..(329,15.22);
\fill[white] (321,15.22) circle[radius=1.5];\fill (321,15.22) circle[radius=1.8] (321,15.22) circle[radius=1.2];
\fill[white] (329,15.22) circle[radius=1.5];\fill (329,15.22) circle[radius=1.8] (329,15.22) circle[radius=1.2];
\draw (313,15.22)..controls(321,23.22)and(329,23.22)..(337,15.22);
\fill[white] (337,15.22) circle[radius=1.5];\fill (337,15.22) circle[radius=1.8] (337,15.22) circle[radius=1.2];
\pwdisks{1.8}{305/15.22,305/15.22}
\draw (289,15.22)..controls(294.33,20.55)and(299.67,20.55)..(305,15.22);}
\pwdeffig{proccase1}{%
\useasboundingbox (0,0) rectangle (113.13,45.25);
\path[draw=black,ipeheavier,fill=ipelightgray] (35.57,29.59)..controls(27.57,32.25)and(22.23,32.25)..(19.57,26.92)..controls(16.9,21.59)and(16.9,10.92)..(19.57,5.59)..controls(22.23,0.25)and(27.57,0.25)..(35.57,2.92)..controls(43.57,5.59)and(54.23,10.92)..(59.57,13.59)..controls(64.9,16.25)and(64.9,16.25)..(59.57,18.92)..controls(54.23,21.59)and(43.57,26.92)..(35.57,29.59)--cycle;
\path[draw=ipepurple,ipeheavier,fill=ipeviolet] (64.98,16.98)..controls(76.9,40.25)and(58.9,42.25)..(55.25,37.2)..controls(51.6,32.14)and(62.29,20.04)..(64.98,16.98);
\path[draw=black,ipeheavier,fill=ipelightgray] (94.23,29.59)..controls(102.23,32.25)and(107.57,32.25)..(110.23,26.92)..controls(112.9,21.59)and(112.9,10.92)..(110.23,5.59)..controls(107.57,0.25)and(102.23,0.25)..(94.23,2.92)..controls(86.23,5.59)and(75.57,10.92)..(70.23,13.59)..controls(64.9,16.25)and(64.9,16.25)..(70.23,18.92)..controls(75.57,21.59)and(86.23,26.92)..(94.23,29.59)--cycle;
\path[draw=ipepurple,ipeheavier] (16.9,16.25)..controls(4.9,24.25)and(0.9,22.25)..(0.9,19.25)..controls(0.9,16.25)and(4.9,12.25)..(16.9,16.25);
\path[draw=ipepurple,ipeheavier] (30.97,31.06)..controls(36.23,43.15)and(29.23,45.92)..(27.25,43.66)..controls(25.26,41.4)and(28.29,34.11)..(30.97,31.06);
\pwdisks{1.8}{30.82/31.18}
\fill[black] (30.82,31.18) circle[radius=1.5];\fill[black] (30.82,31.18) circle[radius=1.8] (30.82,31.18) circle[radius=1.2];
\pwdisks{1.8}{30.82/31.18}
\path[draw=ipepurple,ipeheavier] (86.94,26.72)..controls(94.12,40.86)and(85.02,39.1)..(82.55,36.33)..controls(80.09,33.56)and(84.25,29.77)..(86.94,26.72);
\path[draw=ipepurple,ipeheavier] (81.87,7.99)..controls(73.38,5.06)and(68.68,6.93)..(68.65,4.65)..controls(68.63,2.37)and(73.27,-4.07)..(81.95,7.63);
\pwdisks{1.8}{17.25/16.25}
\fill[black] (17.25,16.25) circle[radius=1.5];\fill[black] (17.25,16.25) circle[radius=1.8] (17.25,16.25) circle[radius=1.2];
\pwdisks{1.8}{17.25/16.25}
\pwdisks{1.8}{86.94/26.91}
\fill[black] (86.94,26.91) circle[radius=1.5];\fill[black] (86.94,26.91) circle[radius=1.8] (86.94,26.91) circle[radius=1.2];
\pwdisks{1.8}{86.94/26.91,81.72/7.92}
\fill[black] (81.72,7.92) circle[radius=1.5];\fill[black] (81.72,7.92) circle[radius=1.8] (81.72,7.92) circle[radius=1.2];
\pwdisks{1.8}{81.72/7.92}
\node[ipel,font=\footnotesize] at (24.9,16.25) {$\overline{B}_{1}$};
\node[ipel,font=\footnotesize] at (92.9,12.25) {$\overline{B}_{2}$};
\node[ipel,font=\footnotesize] at (60.9,8.25) {$v$};
\node[ipel,font=\footnotesize] at (56.47,29.72) {$H$};
\path[draw=black,fill=black] (64.66,14.19)..controls(65.38,14.19)and(66.04,14.57)..(66.4,15.18)..controls(66.76,15.79)and(66.76,16.55)..(66.4,17.16)..controls(66.04,17.78)and(65.38,18.15)..(64.66,18.15);
\path[draw=black,fill=black] (64.71,18.15)..controls(64,18.16)and(63.33,17.78)..(62.97,17.17)..controls(62.6,16.56)and(62.6,15.8)..(62.95,15.19)..controls(63.31,14.57)and(63.97,14.19)..(64.68,14.18);}
\pwdeffig{rcater}{%
\useasboundingbox (0,0) rectangle (32.4,40.29);
\path[fill=pwCat] (16.2,4.09)--(0.2,28.09)--(16.2,40.09)--(32.2,28.09)--cycle;
\draw[ipefat,fill] (16.12,4.92) circle[radius=3.87];
\pwdisks{1.8}{16.07/4.85}}
\pwdeffig{rroot1}{%
\useasboundingbox (0,0) rectangle (39.4,38.9);
\draw[ipefat] (19.7,3.2)--(3.7,35.2)--(35.7,35.2)--(19.7,3.2);
\pwdisks{3}{3.7/35.2,35.7/35.2}
\fill[black] (17.2,0.7) rectangle (22.2,5.7);\fill[black] (16.7,0.2) rectangle (22.7,6.2) (17.7,1.2) rectangle (21.7,5.2);}
\pwdeffig{rroot2}{%
\useasboundingbox (0,0) rectangle (39.4,38.9);
\draw[ipefat] (3.7,35.2)--(19.7,3.2)--(19.7,35.2);
\draw[ipefat] (19.7,3.2)--(35.7,35.2);
\pwdisks{3}{3.7/35.2,19.7/35.2,35.7/35.2}
\fill[black] (17.2,0.7) rectangle (22.2,5.7);\fill[black] (16.7,0.2) rectangle (22.7,6.2) (17.7,1.2) rectangle (21.7,5.2);
\pwdisks{3}{11.7/19.2,19.7/19.2,27.7/19.2}}
\pwdeffig{rroot3}{%
\useasboundingbox (0,0) rectangle (39.4,38.9);
\draw[ipefat] (19.7,3.2)--(19.7,19.2)--(3.7,35.2);
\draw[ipefat] (19.7,19.2)--(35.7,35.2);
\pwdisks{3}{3.7/35.2}
\fill[black] (17.2,0.7) rectangle (22.2,5.7);\fill[black] (16.7,0.2) rectangle (22.7,6.2) (17.7,1.2) rectangle (21.7,5.2);
\pwdisks{3}{35.7/35.2,19.7/19.2,27.7/27.2,11.7/27.2}}
\pwdeffig{seqff}{%
\useasboundingbox (0,0) rectangle (54.27,22.65);
\path[fill=pwZone] (3.4,19.1)--(51.4,19.1)--(51.4,3.1)--(3.4,3.1)--cycle;
\pwdisks{1.8}{51.77/18.5,51.77/2.5}
\path[draw,ipefat,fill=white] (3.28,19.45) ellipse[x radius=2.18,y radius=2.09];
\path[draw,ipefat,fill=white] (3.28,3.45) ellipse[x radius=2.18,y radius=2.09];}
\pwdeffig{sequence1}{%
\useasboundingbox (0,0) rectangle (24.9,9.4);
\path[fill=pwSeq] (2.2,7.37)..controls(0.2,6.03)and(0.2,3.37)..(2.2,2.03)..controls(4.2,0.7)and(8.2,0.7)..(12.2,0.7)..controls(16.2,0.7)and(20.2,0.7)..(22.2,1.37)..controls(24.2,2.03)and(24.2,3.37)..(24.2,4.7)..controls(24.2,6.03)and(24.2,7.37)..(22.2,8.03)..controls(20.2,8.7)and(16.2,8.7)..(14.2,8.7)..controls(12.2,8.7)and(12.2,8.7)..(10.2,8.7)..controls(8.2,8.7)and(4.2,8.7)..(2.2,7.37)--cycle;
\pwdisks{1.8}{20.08/4.82,4.76/4.79}}
\pwdeffig{sequencwicks}{%
\useasboundingbox (0,0) rectangle (24.9,9.4);
\path[fill=pwSeq] (2.2,7.37)..controls(0.2,6.03)and(0.2,3.37)..(2.2,2.03)..controls(4.2,0.7)and(8.2,0.7)..(12.2,0.7)..controls(16.2,0.7)and(20.2,0.7)..(22.2,1.37)..controls(24.2,2.03)and(24.2,3.37)..(24.2,4.7)..controls(24.2,6.03)and(24.2,7.37)..(22.2,8.03)..controls(20.2,8.7)and(16.2,8.7)..(14.2,8.7)..controls(12.2,8.7)and(12.2,8.7)..(10.2,8.7)..controls(8.2,8.7)and(4.2,8.7)..(2.2,7.37)--cycle;}
\pwdeffig{seqw}{%
\useasboundingbox (0,0) rectangle (19.05,9.58);
\path[fill=pwSeq] (1.65,7.55)..controls(0.2,6.13)and(0.44,3.25)..(2.02,1.89)..controls(3.6,0.53)and(6.51,0.69)..(9.24,0.7)..controls(11.96,0.71)and(14.5,0.58)..(16.07,1.24)..controls(17.65,1.9)and(18.25,3.35)..(18.35,4.75)..controls(18.45,6.14)and(18.05,7.47)..(16.48,8.15)..controls(14.91,8.82)and(12.16,8.83)..(10.79,8.84)..controls(9.42,8.85)and(9.42,8.85)..(7.84,8.88)..controls(6.26,8.9)and(3.11,8.96)..(1.65,7.55)--cycle;
\pwdisks{1.8}{9.3/4.97}}
\pwdeffig{square}{%
\useasboundingbox (0,0) rectangle (18,18);
\draw[ipeultrafat] (1,17)--(1,1)--(17,1)--(17,17)--cycle;}
\pwdeffig{stairbisa}{%
\useasboundingbox (0,0) rectangle (291.9,42.8);
\draw (278.5,13.4)--(290.5,13.4);
\draw (146.5,29.4)--(158.5,29.4);
\draw[ipeheavier] (2.5,29.4)--(2.5,13.4)--(114.5,13.4)--(114.5,29.4)--cycle;
\pwdisks{1.8}{2.5/29.4,18.5/29.4,34.5/29.4,50.5/29.4,66.5/29.4,82.5/29.4,98.5/29.4,114.5/29.4,2.5/13.4,18.5/13.4,34.5/13.4,50.5/13.4,66.5/13.4,82.5/13.4,98.5/13.4,114.5/13.4}
\draw[ipeheavier] (18.5,29.4)--(18.5,13.4);
\draw[ipeheavier] (34.5,29.4)--(34.5,13.4);
\draw[ipeheavier] (50.5,29.4)--(50.5,13.4);
\draw[ipeheavier] (66.5,29.4)--(66.5,13.4);
\draw[ipeheavier] (82.5,29.4)--(82.5,13.4);
\draw[ipeheavier] (98.5,29.4)--(98.5,13.4);
\draw (146.5,29.4)--(162.5,13.4);
\draw (290.5,13.4)--(274.5,29.4);
\draw[ipeheavier] (158.5,29.4)--(162.5,13.4);
\draw[ipeheavier] (162.5,13.4)--(170.5,29.4);
\draw[ipeheavier] (162.5,13.4)--(182.5,29.4);
\draw[ipeheavier] (162.5,13.4)--(194.5,29.4);
\draw[ipeheavier] (194.5,29.4)--(174.5,13.4);
\draw[ipeheavier] (194.5,29.4)--(186.5,13.4)--(194.5,29.4);
\draw[ipeheavier] (194.5,29.4)--(198.5,13.4);
\draw[ipeheavier] (194.5,29.4)--(210.5,13.4);
\draw[ipeheavier] (210.5,13.4)--(206.5,29.4)--(210.5,13.4);
\draw[ipeheavier] (210.5,13.4)--(218.5,29.4);
\draw[ipeheavier] (210.5,13.4)--(230.5,29.4);
\draw[ipeheavier] (230.5,29.4)--(222.5,13.4);
\draw[ipeheavier] (222.5,13.4)--(242.5,29.4);
\draw[ipeheavier] (242.5,29.4)--(234.5,13.4);
\draw[ipeheavier] (242.5,29.4)--(246.5,13.4);
\draw[ipeheavier] (242.5,29.4)--(258.5,13.4);
\draw[ipeheavier] (242.5,29.4)--(270.5,13.4);
\draw[ipeheavier] (274.5,29.4)--(278.5,13.4);
\draw[ipeheavier] (278.5,13.4)--(266.5,29.4)--(270.5,13.4);
\draw[ipeheavier] (254.5,29.4)--(270.5,13.4);
\pwdisks{1.8}{158.5/29.4,170.5/29.4,162.5/13.4,182.5/29.4,174.5/13.4,186.5/13.4,194.5/29.4,198.5/13.4,206.5/29.4,210.5/13.4,218.5/29.4,230.5/29.4,242.5/29.4,266.5/29.4,274.5/29.4,278.5/13.4,270.5/13.4,258.5/13.4,246.5/13.4,234.5/13.4,222.5/13.4,254.5/29.4}
\draw (206.5,29.4)--(214.5,41.4);
\draw (210.5,13.4)--(214.5,41.4);
\draw (206.5,29.4)--(210.5,41.4)--(210.5,13.4);
\draw (230.5,29.4)--(230.5,41.4)--(222.5,13.4);
\draw (230.5,29.4)--(226.5,41.4);
\draw (226.5,41.4)--(222.5,13.4);
\draw (222.5,41.4)--(230.5,29.4);
\draw (222.5,41.4)--(222.5,13.4);
\draw (158.5,29.4)--(146.5,21.4);
\draw (162.5,13.4)--(146.5,21.4);
\draw (146.5,13.4)--(162.5,13.4);
\draw (146.5,13.4)--(158.5,29.4);
\draw (158.5,29.4)--(166.5,41.4)--(162.5,13.4);
\draw (278.5,13.4)--(290.5,25.4);
\draw (290.5,25.4)--(274.5,29.4);
\draw (234.5,13.4)--(238.5,1.4);
\draw (238.5,1.4)--(242.5,29.4);
\draw (242.5,29.4)--(242.5,1.4);
\draw (242.5,1.4)--(234.5,13.4);
\draw (194.5,29.4)--(194.5,1.4);
\draw (194.5,1.4)--(198.5,13.4);
\draw (194.5,29.4)--(190.5,1.4)--(198.5,13.4);
\draw (194.5,29.4)--(186.5,1.4)--(198.5,13.4);
\draw (270.5,13.4)--(254.5,41.4);
\draw (254.5,41.4)--(254.5,29.4);
\fill[nonzero rule,ipepurple] (145.3,12.2) rectangle (147.7,14.6) (145.3,20.2) rectangle (147.7,22.6) (145.3,28.2) rectangle (147.7,30.6) (165.3,40.2) rectangle (167.7,42.6) (209.3,40.2) rectangle (211.7,42.6) (213.3,40.2) rectangle (215.7,42.6) (221.3,40.2) rectangle (223.7,42.6) (225.3,40.2) rectangle (227.7,42.6) (229.3,40.2) rectangle (231.7,42.6) (185.3,0.2) rectangle (187.7,2.6) (189.3,0.2) rectangle (191.7,2.6) (193.3,0.2) rectangle (195.7,2.6) (237.3,0.2) rectangle (239.7,2.6) (241.3,0.2) rectangle (243.7,2.6) (253.3,40.2) rectangle (255.7,42.6) (289.3,24.2) rectangle (291.7,26.6) (289.3,12.2) rectangle (291.7,14.6);
\draw (278.5,13.4)--(290.5,37.4)--(274.5,29.4);
\fill[nonzero rule,ipepurple] (289.3,36.2) rectangle (291.7,38.6);
\fill[nonzero rule,ipeseagreen] (0.7,19.6) rectangle (4.3,23.2) (16.7,19.6) rectangle (20.3,23.2) (32.7,19.6) rectangle (36.3,23.2) (48.7,19.6) rectangle (52.3,23.2) (64.7,19.6) rectangle (68.3,23.2) (80.7,19.6) rectangle (84.3,23.2) (96.7,19.6) rectangle (100.3,23.2) (112.7,19.6) rectangle (116.3,23.2);
\draw[ipeheavier] (158.5,29.4)--(274.5,29.4);
\draw[ipeheavier] (162.5,13.4)--(278.5,13.4);
\pwdisks[ipeorange]{1.8}{158.5/29.4,274.5/29.4}}
\pwdeffig{typ_2_pw}{%
\useasboundingbox (0,0) rectangle (219.8,29);
\draw (161.9,26.5)--(161.9,10.5);
\draw (145.9,18.5)--(145.9,2.5);
\path[fill=pwBulbBlock,fill opacity=0.3] (25.9,26.5)--(33.9,10.5)--(25.9,2.5)--(41.9,10.5)--(25.9,26.5);
\draw (73.9,18.5)--(81.9,2.5);
\path[fill=pwBulbBlock,fill opacity=0.3] (161.9,26.5)--(161.9,2.5)--(185.9,2.5)--(193.9,10.5)--(193.9,26.5)--(161.9,26.5);
\path[fill=pwBulbBlock,fill opacity=0.3] (65.9,26.5)--(73.9,26.5)--(73.9,18.5)--(81.9,2.5)--(65.9,2.5)--(73.9,10.5)--(65.9,26.5);
\draw (1.9,10.5)--(9.9,2.5);
\draw (9.9,2.5)--(9.9,10.5);
\draw (1.9,26.5)--(25.9,26.5);
\draw (1.9,26.5)--(9.9,18.5);
\draw (1.9,26.5)--(1.9,18.5);
\draw (17.9,10.5)--(17.9,2.5);
\draw (17.9,2.5)--(25.9,10.5);
\draw (145.9,26.5)--(209.9,26.5);
\draw (25.9,26.5)--(25.9,18.5);
\draw (25.9,26.5)--(33.9,10.5)--(25.9,2.5);
\draw (33.9,26.5)--(41.9,18.5);
\draw (33.9,26.5)--(49.9,18.5);
\draw (57.9,26.5)--(49.9,10.5)--(41.9,2.5);
\draw (41.9,2.5)--(65.9,10.5)--(57.9,26.5);
\draw (65.9,26.5)--(89.9,26.5);
\draw (73.9,26.5)--(73.9,18.5);
\draw (73.9,26.5)--(81.9,18.5);
\draw (89.9,26.5)--(89.9,18.5);
\draw (89.9,26.5)--(97.9,18.5);
\draw (89.9,26.5)--(105.9,26.5);
\draw (81.9,2.5)--(81.9,10.5);
\draw (113.9,26.5)--(137.9,26.5);
\draw (121.9,26.5)--(113.9,10.5)--(121.9,2.5);
\draw (121.9,2.5)--(129.9,18.5)--(121.9,26.5);
\draw (137.9,26.5)--(145.9,18.5);
\draw (137.9,26.5)--(137.9,18.5);
\draw (113.9,26.5)--(105.9,18.5);
\draw (121.9,26.5)--(121.9,14.5);
\draw (121.9,14.5)--(121.9,2.5);
\draw (129.9,10.5)--(137.9,2.5);
\draw (137.9,10.5)--(137.9,2.5);
\draw (161.9,26.5)--(153.9,10.5);
\draw (145.9,26.5)--(153.9,18.5);
\draw (161.9,10.5)--(161.9,2.5);
\draw (161.9,2.5)--(169.9,10.5);
\draw (161.9,26.5)--(169.9,10.5);
\draw (161.9,26.5)--(177.9,10.5)--(161.9,2.5);
\draw (177.9,26.5)--(177.9,18.5);
\draw (177.9,26.5)--(185.9,18.5);
\draw (185.9,18.5)--(185.9,2.5);
\draw (193.9,26.5)--(193.9,10.5)--(185.9,2.5);
\draw (193.9,26.5)--(201.9,18.5)--(209.9,18.5);
\draw (185.9,2.5)--(209.9,10.5);
\draw (209.9,26.5)--(217.9,26.5);
\draw (209.9,26.5)--(217.9,18.5);
\draw (209.9,2.5)--(217.9,2.5);
\draw (185.9,2.5)--(201.9,10.5);
\pwdisks{1.2}{1.9/26.5,1.9/18.5,9.9/18.5,9.9/26.5,1.9/10.5,1.9/2.5}
\draw (153.9,10.5)--(145.9,2.5);
\draw (209.9,18.5)--(217.9,18.5);
\draw (1.9,18.5)--(9.9,18.5)--(9.9,26.5);
\draw (17.9,18.5)--(25.9,18.5);
\draw (9.9,18.5)--(17.9,18.5);
\draw (9.9,26.5)--(25.9,18.5);
\pwdisks{1.2}{17.9/22.5,25.9/18.5,9.9/10.5,9.9/2.5,17.9/2.5,17.9/10.5,25.9/10.5,33.9/10.5,41.9/10.5,33.9/26.5,41.9/18.5,49.9/18.5,57.9/26.5,49.9/10.5,57.9/10.5}
\draw (57.9,26.5)--(57.9,18.5);
\draw (57.9,10.5)--(41.9,2.5);
\draw (65.9,2.5)--(73.9,10.5)--(65.9,26.5);
\draw (89.9,26.5)--(85.9,18.5);
\draw (145.9,2.5)--(157.9,6.5);
\draw (217.9,18.5)--(217.9,10.5);
\pwdisks{1.2}{65.9/26.5,73.9/10.5,65.9/10.5,89.9/26.5,73.9/26.5,73.9/18.5,81.9/18.5,81.9/10.5,89.9/10.5,85.9/18.5,89.9/18.5,97.9/18.5,105.9/26.5,105.9/18.5,113.9/26.5,121.9/26.5,129.9/18.5,121.9/14.5,113.9/10.5,129.9/10.5,137.9/10.5,137.9/18.5,137.9/26.5,145.9/18.5,145.9/2.5,153.9/18.5,145.9/26.5,161.9/26.5,153.9/10.5,157.9/6.5,161.9/2.5,169.9/10.5,177.9/10.5,177.9/18.5,177.9/26.5,193.9/26.5,185.9/26.5,185.9/18.5,169.9/26.5,153.9/26.5,209.9/26.5,201.9/18.5,201.9/26.5,209.9/18.5,217.9/18.5,217.9/26.5,217.9/10.5,217.9/2.5,209.9/2.5,209.9/10.5,201.9/10.5,193.9/10.5,201.9/2.5,177.9/2.5,161.9/14.5,57.9/18.5,93.9/10.5,97.9/10.5,101.9/10.5,105.9/10.5,141.9/10.5,133.9/10.5}
\draw (133.9,10.5)--(137.9,2.5);
\draw (141.9,10.5)--(145.9,2.5);
\draw (177.9,2.5)--(181.9,10.5);
\pwdisks{1.2}{181.9/10.5}
\draw (33.9,26.5)--(57.9,26.5);
\draw (1.9,2.5)--(65.9,2.5);
\draw (121.9,2.5)--(145.9,2.5);
\draw (161.9,2.5)--(201.9,2.5);
\draw (209.9,10.5)--(209.9,2.5);
\pwdisks{1.2}{185.9/2.5}
\pwpoles{145.9/2.5,153.9/10.5,161.9/26.5,193.9/26.5}
\pwdisks{1.2}{137.9/2.5,65.9/2.5}
\draw (65.9,2.5)--(81.9,2.5);
\draw (81.9,2.5)--(97.9,2.5);
\draw (105.9,2.5)--(121.9,2.5);
\pwpoles{65.9/2.5}
\draw (25.9,26.5)--(41.9,10.5)--(25.9,2.5);
\pwdisks{1.2}{25.9/26.5}
\pwpoles{25.9/26.5}
\pwdisks{1.2}{25.9/2.5}
\pwpoles{25.9/2.5}
\pwdisks{1.2}{41.9/2.5}
\pwpoles{41.9/2.5}
\pwdisks{1.2}{105.9/2.5,113.9/2.5,121.9/2.5,81.9/2.5,97.9/2.5}
\pwpoles{89.9/2.5}
\draw (89.9,10.5)--(105.9,10.5);
\draw (97.9,10.5)--(97.9,2.5);
\pwdisks{1.2}{81.9/2.5}
\pwpoles{81.9/2.5}}
\pwdeffig{uptriangle}{%
\useasboundingbox (0,0) rectangle (18,18);
\draw[ipeultrafat] (1,17)--(9,1)--(17,17)--cycle;}
\pwdeffig{zonef}{%
\useasboundingbox (0,0) rectangle (37,21);
\path[fill=pwZone] (2.5,18.5)--(2.5,2.5)--(34.5,2.5)--(34.5,18.5)--cycle;
\path[fill=white] (2.5,18.5) circle[radius=1.36];
\fill (2.5,18.5) circle[radius=1.8] (2.5,18.5) circle[radius=1.2];
\pwdisks{1.8}{34.5/18.5,34.5/2.5}
\fill (2.5,2.5) circle[radius=1.8] (2.5,2.5) circle[radius=1.2];
\path[fill=white] (2.5,2.5) circle[radius=1.36];
\fill (2.5,2.5) circle[radius=1.8] (2.5,2.5) circle[radius=1.2];}
\pwdeffig{zroot1}{%
\useasboundingbox (0,0) rectangle (54.9,39.4);
\draw[ipefat] (3.2,19.7)--(19.2,19.7);
\draw[ipefat] (19.2,19.7)--(51.2,35.7)--(51.2,3.7)--(19.2,19.7);
\pwdisks{3}{51.2/35.7,51.2/3.7}
\fill[black] (0.7,17.2) rectangle (5.7,22.2);\fill[black] (0.2,16.7) rectangle (6.2,22.7) (1.2,17.7) rectangle (5.2,21.7);
\pwdisks{3}{19.2/19.7}}
\pwdeffig{zroot2}{%
\useasboundingbox (0,0) rectangle (54.9,39.4);
\draw[ipefat] (51.2,35.7)--(19.2,19.7)--(51.2,19.7);
\draw[ipefat] (19.2,19.7)--(51.2,3.7);
\pwdisks{3}{51.2/35.7,51.2/19.7,51.2/3.7,19.2/19.7}
\draw[ipefat] (3.2,19.7)--(19.2,19.7);
\fill[black] (0.7,17.2) rectangle (5.7,22.2);\fill[black] (0.2,16.7) rectangle (6.2,22.7) (1.2,17.7) rectangle (5.2,21.7);
\pwdisks{3}{35.2/27.7,35.2/19.7,35.2/11.7}}
\pwdeffig{zroot3}{%
\useasboundingbox (0,0) rectangle (54.9,39.4);
\draw[ipefat] (3.2,19.7)--(19.2,19.7);
\draw[ipefat] (19.2,19.7)--(35.2,19.7)--(51.2,35.7);
\draw[ipefat] (35.2,19.7)--(51.2,3.7);
\pwdisks{3}{51.2/35.7,51.2/3.7,35.2/19.7}
\fill[black] (0.7,17.2) rectangle (5.7,22.2);\fill[black] (0.2,16.7) rectangle (6.2,22.7) (1.2,17.7) rectangle (5.2,21.7);
\pwdisks{3}{19.2/19.7,43.2/27.7,43.2/11.7}
\draw[ipefat] (19.2,27.7)--(19.2,19.7);
\draw[ipefat] (19.2,35.7)--(19.2,27.7);
\pwdisks{3}{19.2/35.7}}
\pwdeffig{zroot4}{%
\useasboundingbox (0,0) rectangle (70.9,39.4);
\draw[ipefat] (3.2,19.7)--(19.2,19.7);
\draw[ipefat] (19.2,19.7)--(35.2,19.7);
\draw[ipefat] (35.2,19.7)--(51.2,19.7)--(67.2,35.7);
\draw[ipefat] (51.2,19.7)--(67.2,3.7);
\pwdisks{3}{67.2/35.7,67.2/3.7,51.2/19.7,35.2/19.7,59.2/27.7,59.2/11.7}
\fill[black] (0.7,17.2) rectangle (5.7,22.2);\fill[black] (0.2,16.7) rectangle (6.2,22.7) (1.2,17.7) rectangle (5.2,21.7);
\pwdisks{3}{19.2/19.7}}
\pwdeffig{bulbpathschords}{%
\useasboundingbox (0,0) rectangle (436,121);
\draw[ipefat] (12,69.9)--(28,99.9);
\draw[ipefat] (28,99.9)--(50,99.9);
\draw[ipefat] (50,99.9)--(72,99.9);
\draw[ipefat] (72,99.9)--(94,99.9);
\draw[ipefat] (94,99.9)--(116,99.9);
\draw[ipefat] (116,99.9)--(132,69.9);
\draw[ipefat] (12,69.9)--(28,39.9);
\draw[ipefat] (28,39.9)--(57,39.9);
\draw[ipefat] (57,39.9)--(87,39.9);
\draw[ipefat] (87,39.9)--(116,39.9);
\draw[ipefat] (116,39.9)--(132,69.9);
\draw[ipefat,draw=pwPencil] (12,69.9)--(50,99.9);
\draw[ipefat,draw=pwPencil] (132,69.9)--(109,54.9);
\draw[ipefat,draw=pwPencil] (109,54.9)--(87,39.9);
\draw[ipefat,draw=pwCross] (94,99.9)--(57,39.9);
\draw[ipeheavier] (72,99.9)--(75.8,108.1);
\draw[ipeheavier] (72,99.9)--(68.2,108.1);
\draw[ipeheavier] (28,39.9)--(21.3,32.4);
\draw[ipeheavier] (28,39.9)--(29.4,30);
\draw[ipeheavier] (116,39.9)--(118.9,30.3);
\node[pwpole] at (12,69.9) {};
\node[pwpole] at (132,69.9) {};
\node[pwv] at (28,99.9) {};
\node[pwv] at (50,99.9) {};
\node[pwv] at (72,99.9) {};
\node[pwv] at (94,99.9) {};
\node[pwv] at (116,99.9) {};
\node[pwv] at (28,39.9) {};
\node[pwv] at (57,39.9) {};
\node[pwv] at (87,39.9) {};
\node[pwv] at (116,39.9) {};
\node[pwv] at (109,54.9) {};
\node[pwv,minimum size=2.8bp] at (75.8,108.1) {};
\node[pwv,minimum size=2.8bp] at (68.2,108.1) {};
\node[pwv,minimum size=2.8bp] at (21.3,32.4) {};
\node[pwv,minimum size=2.8bp] at (29.4,30) {};
\node[pwv,minimum size=2.8bp] at (118.9,30.3) {};
\node[font=\small,left=2.5bp] at (12,69.9) {$p_1$};
\node[font=\small,right=2.5bp] at (132,69.9) {$p_2$};
\node[font=\small,above=9bp] at (72,99.9) {$P_{\rm up}$};
\node[font=\small,below=2.5bp] at (87,39.9) {$P_{\rm down}$};
\node[font=\small] at (72,8) {(a)};
\draw[ipefat] (178,69.9)--(203,101.9);
\draw[ipefat] (203,101.9)--(253,101.9);
\draw[ipefat] (253,101.9)--(278,69.9);
\draw[ipefat] (178,69.9)--(203,37.9);
\draw[ipefat] (203,37.9)--(253,37.9);
\draw[ipefat] (253,37.9)--(278,69.9);
\draw[ipefat,draw=pwHoriz] (178,69.9)--(228,81.9);
\draw[ipefat,draw=pwHoriz] (228,81.9)--(278,69.9);
\draw[ipefat,draw=pwHoriz] (178,69.9)--(278,69.9);
\draw[ipefat,draw=pwPencil] (178,69.9)--(253,101.9);
\node[pwpole] at (178,69.9) {};
\node[pwpole] at (278,69.9) {};
\node[pwv] at (203,101.9) {};
\node[pwv] at (253,101.9) {};
\node[pwv] at (203,37.9) {};
\node[pwv] at (253,37.9) {};
\node[pwv] at (228,81.9) {};
\node[font=\small,left=2.5bp] at (178,69.9) {$p_1$};
\node[font=\small,right=2.5bp] at (278,69.9) {$p_2$};
\node[font=\small] at (228,8) {(b)};
\draw[ipefat] (324,69.9)--(346,99.9);
\draw[ipefat] (346,99.9)--(374,99.9);
\draw[ipefat] (374,99.9)--(402,99.9);
\draw[ipefat] (402,99.9)--(424,69.9);
\draw[ipefat] (324,69.9)--(357,39.9);
\draw[ipefat] (357,39.9)--(391,39.9);
\draw[ipefat] (391,39.9)--(424,69.9);
\draw[ipefat,draw=pwPencil] (324,69.9)--(354,79.9);
\draw[ipefat,draw=pwPencil] (354,79.9)--(374,99.9);
\draw[ipeheavier] (346,99.9)--(350.2,109);
\draw[ipeheavier] (346,99.9)--(341.8,109);
\node[pwpole] at (324,69.9) {};
\node[pwpole] at (424,69.9) {};
\node[pwv] at (346,99.9) {};
\node[pwv] at (374,99.9) {};
\node[pwv] at (402,99.9) {};
\node[pwv] at (354,79.9) {};
\node[pwv] at (357,39.9) {};
\node[pwv] at (391,39.9) {};
\node[pwv,minimum size=2.8bp] at (350.2,109) {};
\node[pwv,minimum size=2.8bp] at (341.8,109) {};
\node[font=\small,left=2.5bp] at (324,69.9) {$p_1$};
\node[font=\small,right=2.5bp] at (424,69.9) {$p_2$};
\node[font=\small,left=2.5bp] at (346,99.9) {$z$};
\node[font=\small,above=2.5bp] at (374,99.9) {$b$};
\node[font=\small,below=2.5bp] at (354,79.9) {$a$};
\node[font=\small] at (374,8) {(c)};}
\pwdeffig{bulblinks}{%
\useasboundingbox (0,0) rectangle (434,211.9);
\begin{scope}[transparency group,opacity=0.75]\draw[line width=9bp,line cap=round,line join=round,draw=pwPencilFill] (12,160)--(78,190) (12,160)--(38,179) (38,179)--(78,190) (12,160)--(56,167) (56,167)--(78,190);\end{scope}
\draw[ipefat] (12,160)--(26,190);
\draw[ipefat] (26,190)--(52,190);
\draw[ipefat] (52,190)--(78,190);
\draw[ipefat] (78,190)--(104,190);
\draw[ipefat] (104,190)--(118,160);
\draw[ipefat] (12,160)--(42,136);
\draw[ipefat] (42,136)--(88,136);
\draw[ipefat] (88,136)--(118,160);
\draw[ipefat,draw=pwPencil] (12,160)--(78,190);
\draw[ipefat,draw=pwPencil] (12,160)--(38,179);
\draw[ipefat,draw=pwPencil] (38,179)--(78,190);
\draw[ipefat,draw=pwPencil] (12,160)--(56,167);
\draw[ipefat,draw=pwPencil] (56,167)--(78,190);
\node[pwpole] at (12,160) {};
\node[pwpole] at (118,160) {};
\node[pwv] at (26,190) {};
\node[pwv] at (52,190) {};
\node[pwv] at (78,190) {};
\node[pwv] at (104,190) {};
\node[pwv] at (42,136) {};
\node[pwv] at (88,136) {};
\node[pwv] at (38,179) {};
\node[pwv] at (56,167) {};
\node[font=\small,left=2.5bp] at (12,160) {$p_1$};
\node[font=\small,right=2.5bp] at (118,160) {$p_2$};
\node[font=\small,above=2.5bp] at (78,190) {$q$};
\node[font=\small] at (65,114) {(a)};
\draw[ipefat,draw=pwLateral] (164,160)--(178,190);
\draw[ipefat,draw=pwLateral] (178,190)--(204,190);
\draw[ipefat] (204,190)--(230,190);
\draw[ipefat] (230,190)--(256,190);
\draw[ipefat] (256,190)--(270,160);
\draw[ipefat] (164,160)--(194,136);
\draw[ipefat] (194,136)--(240,136);
\draw[ipefat] (240,136)--(270,160);
\draw[ipefat,draw=pwLateral] (164,160)--(186,174);
\draw[ipefat,draw=pwLateral] (186,174)--(204,190);
\node[pwpole] at (164,160) {};
\node[pwpole] at (270,160) {};
\node[pwv] at (178,190) {};
\node[pwbase] at (204,190) {};
\node[pwv] at (230,190) {};
\node[pwv] at (256,190) {};
\node[pwv] at (194,136) {};
\node[pwv] at (240,136) {};
\node[pwv] at (186,174) {};
\node[font=\small,left=2.5bp] at (164,160) {$p_1$};
\node[font=\small,right=2.5bp] at (270,160) {$p_2$};
\node[font=\small,above=2.5bp] at (204,190) {$q$};
\node[font=\small] at (217,114) {(b)};
\draw[ipefat,draw=pwLateral] (316,160)--(330,190);
\draw[ipefat] (330,190)--(356,190);
\draw[ipefat] (356,190)--(382,190);
\draw[ipefat] (382,190)--(408,190);
\draw[ipefat] (408,190)--(422,160);
\draw[ipefat] (316,160)--(346,136);
\draw[ipefat] (346,136)--(392,136);
\draw[ipefat] (392,136)--(422,160);
\draw[ipeheavier] (330,190)--(329,199.9);
\draw[ipeheavier] (330,190)--(321.7,195.6);
\node[pwpole] at (316,160) {};
\node[pwpole] at (422,160) {};
\node[pwbase] at (330,190) {};
\node[pwv] at (356,190) {};
\node[pwv] at (382,190) {};
\node[pwv] at (408,190) {};
\node[pwv] at (346,136) {};
\node[pwv] at (392,136) {};
\node[pwv,minimum size=2.8bp] at (329,199.9) {};
\node[pwv,minimum size=2.8bp] at (321.7,195.6) {};
\node[font=\small,left=2.5bp] at (316,160) {$p_1$};
\node[font=\small,right=2.5bp] at (422,160) {$p_2$};
\node[font=\small,below right=2.5bp] at (330,190) {$q$};
\node[font=\small] at (369,114) {(c)};
\draw[ipefat,draw=pwLateral] (33,54)--(47,84);
\draw[ipefat,draw=pwLateral] (47,84)--(73,84);
\draw[ipefat] (73,84)--(99,84);
\draw[ipefat] (99,84)--(125,84);
\draw[ipefat] (125,84)--(139,54);
\draw[ipefat] (33,54)--(63,30);
\draw[ipefat] (63,30)--(109,30);
\draw[ipefat] (109,30)--(139,54);
\node[pwpole] at (33,54) {};
\node[pwpole] at (139,54) {};
\node[pwv] at (47,84) {};
\node[pwbase] at (73,84) {};
\node[pwv] at (99,84) {};
\node[pwv] at (125,84) {};
\node[pwv] at (63,30) {};
\node[pwv] at (109,30) {};
\node[font=\small,left=2.5bp] at (33,54) {$p_1$};
\node[font=\small,right=2.5bp] at (139,54) {$p_2$};
\node[font=\small,above=2.5bp] at (73,84) {$q$};
\node[font=\small,above=2.5bp] at (47,84) {$x$};
\node[font=\small] at (86,8) {(d)};
\draw[ipefat,draw=pwLateral] (185,54)--(201,84);
\draw[ipefat,draw=pwLateral] (201,84)--(230,84);
\draw[ipefat,draw=pwLateral] (230,84)--(259,84);
\draw[ipefat,draw=pwLateral] (259,84)--(275,54);
\draw[ipefat] (185,54)--(215,30);
\draw[ipefat] (215,30)--(245,30);
\draw[ipefat] (245,30)--(275,54);
\node[pwpole] at (185,54) {};
\node[pwpole] at (275,54) {};
\node[pwv] at (201,84) {};
\node[pwbase] at (230,84) {};
\node[pwv] at (259,84) {};
\node[pwv] at (215,30) {};
\node[pwv] at (245,30) {};
\node[font=\small,left=2.5bp] at (185,54) {$p_1$};
\node[font=\small,right=2.5bp] at (275,54) {$p_2$};
\node[font=\small] at (230,8) {(e)};
\draw[ipefat,draw=pwLateral] (321,54)--(343,84);
\draw[ipefat] (343,84)--(379,84);
\draw[ipefat,draw=pwLateral] (379,84)--(401,54);
\draw[ipefat] (321,54)--(361,30);
\draw[ipefat] (361,30)--(401,54);
\node[pwpole] at (321,54) {};
\node[pwpole] at (401,54) {};
\node[pwbase] at (343,84) {};
\node[pwbase] at (379,84) {};
\node[pwv] at (361,30) {};
\node[font=\small,left=2.5bp] at (321,54) {$p_1$};
\node[font=\small,right=2.5bp] at (401,54) {$p_2$};
\node[font=\small] at (361,8) {(f)};}
\pwdeffig{bulbcrossing}{%
\useasboundingbox (0,0) rectangle (426,106);
\begin{scope}[transparency group,opacity=0.75]\draw[line width=9bp,line cap=round,line join=round,draw=pwCrossFill] (28,92)--(54,32) (28,92)--(50,68) (50,68)--(54,32);\end{scope}
\begin{scope}[transparency group,opacity=0.75]\draw[line width=9bp,line cap=round,line join=round,draw=pwCrossFill] (80,92)--(80,32);\end{scope}
\begin{scope}[transparency group,opacity=0.75]\draw[line width=9bp,line cap=round,line join=round,draw=pwCrossFill] (80,92)--(106,32);\end{scope}
\draw[ipefat] (12,62)--(28,92);
\draw[ipefat] (28,92)--(54,92);
\draw[ipefat] (54,92)--(80,92);
\draw[ipefat] (80,92)--(106,92);
\draw[ipefat] (106,92)--(122,62);
\draw[ipefat] (12,62)--(28,32);
\draw[ipefat] (28,32)--(54,32);
\draw[ipefat] (54,32)--(80,32);
\draw[ipefat] (80,32)--(106,32);
\draw[ipefat] (106,32)--(122,62);
\draw[ipefat,draw=pwCross] (28,92)--(54,32);
\draw[ipefat,draw=pwCross] (28,92)--(50,68);
\draw[ipefat,draw=pwCross] (50,68)--(54,32);
\draw[ipefat,draw=pwCross] (80,92)--(80,32);
\draw[ipefat,draw=pwCross] (80,92)--(106,32);
\node[pwpole] at (12,62) {};
\node[pwpole] at (122,62) {};
\node[pwv] at (28,92) {};
\node[pwv] at (54,92) {};
\node[pwv] at (80,92) {};
\node[pwv] at (106,92) {};
\node[pwv] at (28,32) {};
\node[pwv] at (54,32) {};
\node[pwv] at (80,32) {};
\node[pwv] at (106,32) {};
\node[pwv] at (50,68) {};
\node[font=\small,left=2.5bp] at (12,62) {$p_1$};
\node[font=\small,right=2.5bp] at (122,62) {$p_2$};
\node[font=\small] at (67,8) {(a)};
\draw[ipefat] (168,62)--(188,92);
\draw[ipefat] (188,92)--(218,92);
\draw[ipefat] (218,92)--(248,92);
\draw[ipefat] (248,92)--(268,62);
\draw[ipefat] (168,62)--(188,32);
\draw[ipefat] (188,32)--(218,32);
\draw[ipefat] (218,32)--(248,32);
\draw[ipefat] (248,32)--(268,62);
\draw[ipefat,draw=pwCross,dashed] (188,92)--(248,32);
\draw[ipefat,draw=pwCross,dashed] (248,92)--(188,32);
\node[pwpole] at (168,62) {};
\node[pwpole] at (268,62) {};
\node[pwv] at (188,92) {};
\node[pwv] at (218,92) {};
\node[pwv] at (248,92) {};
\node[pwv] at (188,32) {};
\node[pwv] at (218,32) {};
\node[pwv] at (248,32) {};
\node[font=\small,left=2.5bp] at (168,62) {$p_1$};
\node[font=\small,right=2.5bp] at (268,62) {$p_2$};
\node[font=\small] at (218,8) {(b)};
\begin{scope}[transparency group,opacity=0.75]\draw[line width=9bp,line cap=round,line join=round,draw=pwHorizFill] (314,62)--(364,76) (364,76)--(414,62) (314,62)--(364,48) (364,48)--(414,62) (314,62)--(414,62);\end{scope}
\draw[ipefat] (314,62)--(339,94);
\draw[ipefat] (339,94)--(389,94);
\draw[ipefat] (389,94)--(414,62);
\draw[ipefat] (314,62)--(339,30);
\draw[ipefat] (339,30)--(389,30);
\draw[ipefat] (389,30)--(414,62);
\draw[ipefat,draw=pwHoriz] (314,62)--(364,76);
\draw[ipefat,draw=pwHoriz] (364,76)--(414,62);
\draw[ipefat,draw=pwHoriz] (314,62)--(364,48);
\draw[ipefat,draw=pwHoriz] (364,48)--(414,62);
\draw[ipefat,draw=pwHoriz] (314,62)--(414,62);
\node[pwpole] at (314,62) {};
\node[pwpole] at (414,62) {};
\node[pwv] at (339,94) {};
\node[pwv] at (389,94) {};
\node[pwv] at (339,30) {};
\node[pwv] at (389,30) {};
\node[pwv] at (364,76) {};
\node[pwv] at (364,48) {};
\node[font=\small,left=2.5bp] at (314,62) {$p_1$};
\node[font=\small,right=2.5bp] at (414,62) {$p_2$};
\node[font=\small] at (364,8) {(c)};}
\pwdeffig{bulbimplants}{%
\useasboundingbox (0,0) rectangle (395.9,207.1);
\begin{scope}[transparency group,opacity=0.75]\draw[line width=9bp,line cap=round,line join=round,draw=pwCat] (103.6,167.1)--(97.6,181.1) (97.6,181.1)--(91.6,195.1) (97.6,181.1)--(83.6,177.1) (103.6,167.1)--(113.6,183.1);\end{scope}
\draw[ipefat] (87.6,137.1)--(103.6,167.1);
\draw[ipefat] (103.6,167.1)--(131.6,167.1);
\draw[ipefat] (131.6,167.1)--(159.6,167.1);
\draw[ipefat] (159.6,167.1)--(187.6,167.1);
\draw[ipefat] (187.6,167.1)--(203.6,137.1);
\draw[ipefat] (87.6,137.1)--(117.6,113.1);
\draw[ipefat] (117.6,113.1)--(173.6,113.1);
\draw[ipefat] (173.6,113.1)--(203.6,137.1);
\draw[ipeheavier] (103.6,167.1)--(97.6,181.1);
\draw[ipeheavier] (97.6,181.1)--(91.6,195.1);
\draw[ipeheavier] (97.6,181.1)--(83.6,177.1);
\draw[ipeheavier] (103.6,167.1)--(113.6,183.1);
\draw[ipeheavier] (131.6,167.1)--(137.3,175.3);
\draw[ipeheavier] (131.6,167.1)--(131.6,177.1);
\draw[ipeheavier] (131.6,167.1)--(125.9,175.3);
\draw[ipeheavier] (159.6,167.1)--(159.6,177.1);
\draw[ipeheavier] (117.6,113.1)--(113.4,104);
\draw[ipeheavier] (117.6,113.1)--(121.8,104);
\node[pwpole] at (87.6,137.1) {};
\node[pwpole] at (203.6,137.1) {};
\node[pwv] at (103.6,167.1) {};
\node[pwv] at (131.6,167.1) {};
\node[pwv] at (159.6,167.1) {};
\node[pwv] at (187.6,167.1) {};
\node[pwv] at (117.6,113.1) {};
\node[pwv] at (173.6,113.1) {};
\node[pwv] at (97.6,181.1) {};
\node[pwv] at (91.6,195.1) {};
\node[pwv,minimum size=2.8bp] at (83.6,177.1) {};
\node[pwv,minimum size=2.8bp] at (113.6,183.1) {};
\node[pwv,minimum size=2.8bp] at (137.3,175.3) {};
\node[pwv,minimum size=2.8bp] at (131.6,177.1) {};
\node[pwv,minimum size=2.8bp] at (125.9,175.3) {};
\node[pwv,minimum size=2.8bp] at (159.6,177.1) {};
\node[pwv,minimum size=2.8bp] at (113.4,104) {};
\node[pwv,minimum size=2.8bp] at (121.8,104) {};
\node[font=\small,left=2.5bp] at (87.6,137.1) {$p_1$};
\node[font=\small,right=2.5bp] at (203.6,137.1) {$p_2$};
\node[font=\small,below right=2.5bp] at (103.6,167.1) {$x$};
\node[font=\small] at (143.6,82) {(a)};
\draw[ipeheavier] (273.6,137.1)--(273.6,151.1);
\draw[ipeheavier] (301.6,137.1)--(312.3,146.1);
\draw[ipeheavier] (301.6,137.1)--(305.6,150.5);
\draw[ipeheavier] (301.6,137.1)--(297.6,150.5);
\draw[ipeheavier] (301.6,137.1)--(290.9,146.1);
\fill[black] (247,134.5) rectangle (252.2,139.7);
\fill[black] (271,134.5) rectangle (276.2,139.7);
\node[pwv,minimum size=2.8bp] at (273.6,151.1) {};
\fill[black] (299,134.5) rectangle (304.2,139.7);
\node[pwv,minimum size=2.8bp] at (312.3,146.1) {};
\node[pwv,minimum size=2.8bp] at (305.6,150.5) {};
\node[pwv,minimum size=2.8bp] at (297.6,150.5) {};
\node[pwv,minimum size=2.8bp] at (290.9,146.1) {};
\node[font=\small] at (281,82) {(b)};
\begin{scope}[transparency group,opacity=0.75]\draw[line width=9bp,line cap=round,line join=round,draw=pwSeq] (34,41)--(56,41) (56,41)--(78,41) (78,41)--(100,41) (34,41)--(38.6,51) (34,41)--(29.4,51) (78,41)--(84.3,50) (78,41)--(78,52) (78,41)--(71.7,50) (100,41)--(100,52);\end{scope}
\draw[ipefat] (12,41)--(34,41);
\draw[ipefat] (34,41)--(56,41);
\draw[ipefat] (56,41)--(78,41);
\draw[ipefat] (78,41)--(100,41);
\draw[ipefat] (100,41)--(122,41);
\draw[ipeheavier] (34,41)--(38.6,51);
\draw[ipeheavier] (34,41)--(29.4,51);
\draw[ipeheavier] (78,41)--(84.3,50);
\draw[ipeheavier] (78,41)--(78,52);
\draw[ipeheavier] (78,41)--(71.7,50);
\draw[ipeheavier] (100,41)--(100,52);
\node[pwpole] at (12,41) {};
\node[pwv] at (34,41) {};
\node[pwv] at (56,41) {};
\node[pwv] at (78,41) {};
\node[pwv] at (100,41) {};
\node[pwpole] at (122,41) {};
\node[pwv,minimum size=2.8bp] at (38.6,51) {};
\node[pwv,minimum size=2.8bp] at (29.4,51) {};
\node[pwv,minimum size=2.8bp] at (84.3,50) {};
\node[pwv,minimum size=2.8bp] at (78,52) {};
\node[pwv,minimum size=2.8bp] at (71.7,50) {};
\node[pwv,minimum size=2.8bp] at (100,52) {};
\node[font=\small] at (67,8) {(c)};
\draw[ipeheavier] (174.5,41)--(194.5,41);
\draw[ipeheavier] (194.5,41)--(214.5,41);
\draw[ipeheavier] (214.5,41)--(234.5,41);
\draw[ipeheavier] (174.5,41)--(177.1,51.7);
\draw[ipeheavier] (174.5,41)--(168,49.9);
\draw[ipeheavier] (194.5,41)--(199.2,51);
\draw[ipeheavier] (194.5,41)--(189.9,51);
\draw[ipeheavier] (214.5,41)--(208.2,32);
\draw[ipeheavier] (214.5,41)--(214.5,30);
\draw[ipeheavier] (214.5,41)--(220.8,32);
\draw[ipeheavier] (234.5,41)--(242.3,48.8);
\fill[black] (171.9,38.4) rectangle (177.1,43.6);
\node[pwv] at (194.5,41) {};
\node[pwv] at (214.5,41) {};
\node[pwv] at (234.5,41) {};
\node[pwv,minimum size=2.8bp] at (177.1,51.7) {};
\node[pwv,minimum size=2.8bp] at (168,49.9) {};
\node[pwv,minimum size=2.8bp] at (199.2,51) {};
\node[pwv,minimum size=2.8bp] at (189.9,51) {};
\node[pwv,minimum size=2.8bp] at (208.2,32) {};
\node[pwv,minimum size=2.8bp] at (214.5,30) {};
\node[pwv,minimum size=2.8bp] at (220.8,32) {};
\node[pwv,minimum size=2.8bp] at (242.3,48.8) {};
\node[font=\small] at (205.1,8) {(d)};
\draw[ipeheavier] (332.9,41)--(352.9,41);
\draw[ipeheavier] (352.9,41)--(372.9,41);
\draw[ipeheavier] (332.9,41)--(312.9,41);
\draw[ipeheavier] (312.9,41)--(292.9,41);
\draw[ipeheavier] (332.9,41)--(332.9,52);
\draw[ipeheavier] (352.9,41)--(357.6,51);
\draw[ipeheavier] (352.9,41)--(348.3,51);
\draw[ipeheavier] (292.9,41)--(288.3,31);
\draw[ipeheavier] (292.9,41)--(297.6,31);
\draw[ipeheavier] (372.9,41)--(383.9,41);
\fill[black] (330.3,38.4) rectangle (335.5,43.6);
\node[pwv] at (352.9,41) {};
\node[pwv] at (372.9,41) {};
\node[pwv] at (312.9,41) {};
\node[pwv] at (292.9,41) {};
\node[pwv,minimum size=2.8bp] at (332.9,52) {};
\node[pwv,minimum size=2.8bp] at (357.6,51) {};
\node[pwv,minimum size=2.8bp] at (348.3,51) {};
\node[pwv,minimum size=2.8bp] at (288.3,31) {};
\node[pwv,minimum size=2.8bp] at (297.6,31) {};
\node[pwv,minimum size=2.8bp] at (383.9,41) {};
\node[font=\small] at (336.1,8) {(e)};}
\pwdeffig{bulbpencils}{%
\useasboundingbox (0,0) rectangle (370,124);
\begin{scope}[transparency group,opacity=0.75]\draw[line width=9bp,line cap=round,line join=round,draw=pwPencilFill] (12,56)--(56,102) (12,56)--(70,80) (70,80)--(112,102) (12,56)--(140,102) (56,102)--(84,102) (84,102)--(112,102) (112,102)--(140,102) (56,102)--(60.2,111.1) (56,102)--(51.8,111.1) (84,102)--(84,112) (112,102)--(116.2,111.1) (112,102)--(107.8,111.1);\end{scope}
\draw[ipefat] (12,56)--(28,102);
\draw[ipefat] (28,102)--(56,102);
\draw[ipefat] (56,102)--(84,102);
\draw[ipefat] (84,102)--(112,102);
\draw[ipefat] (112,102)--(140,102);
\draw[ipefat] (140,102)--(168,102);
\draw[ipefat] (168,102)--(184,56);
\draw[ipefat] (12,56)--(62,30);
\draw[ipefat] (62,30)--(136,30);
\draw[ipefat] (136,30)--(184,56);
\draw[ipeheavier] (28,102)--(27,111.9);
\draw[ipeheavier] (28,102)--(19.7,107.6);
\draw[ipefat,draw=pwPencil] (12,56)--(56,102);
\draw[ipefat,draw=pwPencil] (12,56)--(70,80);
\draw[ipefat,draw=pwPencil] (70,80)--(112,102);
\draw[ipefat,draw=pwPencil] (12,56)--(140,102);
\draw[ipeheavier] (56,102)--(60.2,111.1);
\draw[ipeheavier] (56,102)--(51.8,111.1);
\draw[ipeheavier] (84,102)--(84,112);
\draw[ipeheavier] (112,102)--(116.2,111.1);
\draw[ipeheavier] (112,102)--(107.8,111.1);
\draw[ipeheavier] (140,102)--(140,112);
\draw[ipefat,draw=pwCross] (140,102)--(136,30);
\node[pwpole] at (12,56) {};
\node[pwpole] at (184,56) {};
\node[pwv] at (28,102) {};
\node[pwv] at (56,102) {};
\node[pwv] at (84,102) {};
\node[pwv] at (112,102) {};
\node[pwv] at (140,102) {};
\node[pwv] at (168,102) {};
\node[pwv] at (62,30) {};
\node[pwv] at (136,30) {};
\node[pwv,minimum size=2.8bp] at (27,111.9) {};
\node[pwv,minimum size=2.8bp] at (19.7,107.6) {};
\node[pwv] at (70,80) {};
\node[pwv,minimum size=2.8bp] at (60.2,111.1) {};
\node[pwv,minimum size=2.8bp] at (51.8,111.1) {};
\node[pwv,minimum size=2.8bp] at (84,112) {};
\node[pwv,minimum size=2.8bp] at (116.2,111.1) {};
\node[pwv,minimum size=2.8bp] at (107.8,111.1) {};
\node[pwv,minimum size=2.8bp] at (140,112) {};
\node[font=\small,left=2.5bp] at (12,56) {$p_1$};
\node[font=\small,right=2.5bp] at (184,56) {$p_2$};
\node[font=\small,above=9bp] at (56,102) {$q_1$};
\node[font=\small,above=9bp] at (112,102) {$q_2$};
\node[font=\small,above=9bp] at (140,102) {$q_3$};
\node[font=\small] at (98,8) {(a)};
\begin{scope}[transparency group,opacity=0.75]\draw[line width=9bp,line cap=round,line join=round,draw=pwPencilFill] (230,56)--(294,102);\end{scope}
\begin{scope}[transparency group,opacity=0.75]\draw[line width=9bp,line cap=round,line join=round,draw=pwPencilFill] (358,56)--(326,76) (326,76)--(294,102);\end{scope}
\draw[ipefat] (230,56)--(246,102);
\draw[ipefat] (246,102)--(270,102);
\draw[ipefat] (270,102)--(294,102);
\draw[ipefat] (294,102)--(318,102);
\draw[ipefat] (318,102)--(342,102);
\draw[ipefat] (342,102)--(358,56);
\draw[ipefat] (230,56)--(270,30);
\draw[ipefat] (270,30)--(318,30);
\draw[ipefat] (318,30)--(358,56);
\draw[ipefat,draw=pwPencil] (230,56)--(294,102);
\draw[ipefat,draw=pwPencil] (358,56)--(326,76);
\draw[ipefat,draw=pwPencil] (326,76)--(294,102);
\node[pwpole] at (230,56) {};
\node[pwpole] at (358,56) {};
\node[pwv] at (246,102) {};
\node[pwv] at (270,102) {};
\node[pwv] at (294,102) {};
\node[pwv] at (318,102) {};
\node[pwv] at (342,102) {};
\node[pwv] at (270,30) {};
\node[pwv] at (318,30) {};
\node[pwv] at (326,76) {};
\node[font=\small,left=2.5bp] at (230,56) {$p_1$};
\node[font=\small,right=2.5bp] at (358,56) {$p_2$};
\node[font=\small,above=2.5bp] at (294,102) {$q$};
\node[font=\small] at (294,8) {(b)};}
\pwdeffig{bulblocky}{%
\useasboundingbox (0,0) rectangle (302,136);
\draw[ipefat] (12,70)--(28,100);
\draw[ipefat] (28,100)--(56,100);
\draw[ipefat] (56,100)--(84,100);
\draw[ipefat] (84,100)--(112,100);
\draw[ipefat] (112,100)--(128,70);
\draw[ipefat] (12,70)--(28,40);
\draw[ipefat] (28,40)--(56,40);
\draw[ipefat] (56,40)--(84,40);
\draw[ipefat] (84,40)--(112,40);
\draw[ipefat] (112,40)--(128,70);
\draw[ipeheavier] (56,100)--(60.2,109.1);
\draw[ipeheavier] (56,100)--(51.8,109.1);
\draw[ipeheavier] (84,100)--(84,110);
\draw[ipeheavier] (28,40)--(28,30);
\draw[ipeheavier] (84,40)--(79.8,30.9);
\draw[ipeheavier] (84,40)--(88.2,30.9);
\draw[ipefat,draw=pwPencil] (128,70)--(106,58);
\draw[ipefat,draw=pwPencil] (106,58)--(84,40);
\node[pwpole] at (12,70) {};
\node[pwpole] at (128,70) {};
\node[pwv] at (28,100) {};
\node[pwv] at (56,100) {};
\node[pwv] at (84,100) {};
\node[pwv] at (112,100) {};
\node[pwv] at (28,40) {};
\node[pwv] at (56,40) {};
\node[pwv] at (84,40) {};
\node[pwv] at (112,40) {};
\node[pwv,minimum size=2.8bp] at (60.2,109.1) {};
\node[pwv,minimum size=2.8bp] at (51.8,109.1) {};
\node[pwv,minimum size=2.8bp] at (84,110) {};
\node[pwv,minimum size=2.8bp] at (28,30) {};
\node[pwv,minimum size=2.8bp] at (79.8,30.9) {};
\node[pwv,minimum size=2.8bp] at (88.2,30.9) {};
\node[pwv] at (106,58) {};
\node[font=\small,left=2.5bp] at (12,70) {$p_1$};
\node[font=\small,right=2.5bp] at (128,70) {$p_2$};
\node[font=\small] at (70,8) {(a)};
\draw[ipefat] (174,70)--(190,100);
\draw[ipefat] (190,100)--(218,100);
\draw[ipefat] (218,100)--(246,100);
\draw[ipefat] (246,100)--(274,100);
\draw[ipefat] (274,100)--(290,70);
\draw[ipefat] (174,70)--(204,46);
\draw[ipefat] (204,46)--(260,46);
\draw[ipefat] (260,46)--(290,70);
\draw[ipeheavier] (190,100)--(190,112);
\draw[ipeheavier] (190,112)--(190,124);
\draw[ipeheavier] (190,112)--(180,112);
\draw[ipeheavier] (246,100)--(250.2,109.1);
\draw[ipeheavier] (246,100)--(241.8,109.1);
\node[pwpole] at (174,70) {};
\node[pwpole] at (290,70) {};
\node[pwv] at (190,100) {};
\node[pwv] at (218,100) {};
\node[pwv] at (246,100) {};
\node[pwv] at (274,100) {};
\node[pwv] at (204,46) {};
\node[pwv] at (260,46) {};
\node[pwv] at (190,112) {};
\node[pwv] at (190,124) {};
\node[pwv,minimum size=2.8bp] at (180,112) {};
\node[pwv,minimum size=2.8bp] at (250.2,109.1) {};
\node[pwv,minimum size=2.8bp] at (241.8,109.1) {};
\node[font=\small,left=2.5bp] at (174,70) {$p_1$};
\node[font=\small,right=2.5bp] at (290,70) {$p_2$};
\node[font=\small] at (232,8) {(b)};}
\pwdeffig{bulbdoors}{%
\useasboundingbox (0,0) rectangle (355.3,220);
\begin{scope}[transparency group,opacity=0.75]\draw[line width=9bp,line cap=round,line join=round,draw=pwDoor] (49.6,154)--(65.6,184) (65.6,184)--(91.6,184) (91.6,184)--(91.6,196) (91.6,196)--(91.6,208) (91.6,196)--(101.6,196) (91.6,184)--(82.4,187.7);\end{scope}
\draw[ipefat,draw=pwLateral] (49.6,154)--(65.6,184);
\draw[ipefat,draw=pwLateral] (65.6,184)--(91.6,184);
\draw[ipefat] (91.6,184)--(117.6,184);
\draw[ipefat] (117.6,184)--(143.6,184);
\draw[ipefat] (143.6,184)--(159.6,154);
\draw[ipefat] (49.6,154)--(79.6,130);
\draw[ipefat] (79.6,130)--(129.6,130);
\draw[ipefat] (129.6,130)--(159.6,154);
\draw[ipeheavier] (91.6,184)--(91.6,196);
\draw[ipeheavier] (91.6,196)--(91.6,208);
\draw[ipeheavier] (91.6,196)--(101.6,196);
\draw[ipeheavier] (91.6,184)--(82.4,187.7);
\node[pwpole] at (49.6,154) {};
\node[pwpole] at (159.6,154) {};
\node[pwv] at (65.6,184) {};
\node[pwbase] at (91.6,184) {};
\node[pwv] at (117.6,184) {};
\node[pwv] at (143.6,184) {};
\node[pwv] at (79.6,130) {};
\node[pwv] at (129.6,130) {};
\node[pwv] at (91.6,196) {};
\node[pwv] at (91.6,208) {};
\node[pwv,minimum size=2.8bp] at (101.6,196) {};
\node[pwv,minimum size=2.8bp] at (82.4,187.7) {};
\node[font=\small,left=2.5bp] at (49.6,154) {$p_1$};
\node[font=\small,right=2.5bp] at (159.6,154) {$p_2$};
\node[font=\small,below=2.5bp] at (91.6,184) {$q$};
\node[font=\small] at (104.6,108) {(a)};
\begin{scope}[transparency group,opacity=0.75]\draw[line width=9bp,line cap=round,line join=round,draw=pwDoor] (205.6,154)--(223.6,184) (223.6,184)--(255.6,184) (255.6,184)--(245.6,196) (245.6,196)--(235.6,206) (255.6,184)--(265.6,196) (265.6,196)--(275.6,206) (255.6,184)--(287.6,184) (287.6,184)--(305.6,154);\end{scope}
\draw[ipefat,draw=pwLateral] (205.6,154)--(223.6,184);
\draw[ipefat,draw=pwLateral] (223.6,184)--(255.6,184);
\draw[ipefat,draw=pwLateral] (255.6,184)--(287.6,184);
\draw[ipefat,draw=pwLateral] (287.6,184)--(305.6,154);
\draw[ipefat] (205.6,154)--(241.6,130);
\draw[ipefat] (241.6,130)--(269.6,130);
\draw[ipefat] (269.6,130)--(305.6,154);
\draw[ipeheavier] (255.6,184)--(245.6,196);
\draw[ipeheavier] (245.6,196)--(235.6,206);
\draw[ipeheavier] (255.6,184)--(265.6,196);
\draw[ipeheavier] (265.6,196)--(275.6,206);
\node[pwpole] at (205.6,154) {};
\node[pwpole] at (305.6,154) {};
\node[pwv] at (223.6,184) {};
\node[pwbase] at (255.6,184) {};
\node[pwv] at (287.6,184) {};
\node[pwv] at (241.6,130) {};
\node[pwv] at (269.6,130) {};
\node[pwv] at (245.6,196) {};
\node[pwv] at (235.6,206) {};
\node[pwv] at (265.6,196) {};
\node[pwv] at (275.6,206) {};
\node[font=\small,left=2.5bp] at (205.6,154) {$p_1$};
\node[font=\small,right=2.5bp] at (305.6,154) {$p_2$};
\node[font=\small] at (255.6,108) {(b)};
\draw[ipefat,draw=pwLateral] (12,30)--(52,58);
\draw[ipeheavier] (52,58)--(56.6,68);
\draw[ipeheavier] (52,58)--(47.4,68);
\node[pwpole] at (12,30) {};
\node[pwbase] at (52,58) {};
\node[pwv,minimum size=2.8bp] at (56.6,68) {};
\node[pwv,minimum size=2.8bp] at (47.4,68) {};
\node[font=\small,below=2.5bp] at (12,30) {$p_i$};
\node[font=\small,below right=2.5bp] at (52,58) {$q$};
\node[font=\small] at (34.3,8) {(c)};
\draw[ipefat,draw=pwLateral] (102.6,30)--(116.9,52.2);
\draw[ipefat,draw=pwLateral] (116.9,52.2)--(142.6,58);
\draw[ipeheavier] (142.6,58)--(142.6,69);
\node[pwpole] at (102.6,30) {};
\node[pwbase] at (142.6,58) {};
\node[pwv] at (116.9,52.2) {};
\node[pwv,minimum size=2.8bp] at (142.6,69) {};
\node[font=\small,below=2.5bp] at (102.6,30) {$p_i$};
\node[font=\small,below right=2.5bp] at (142.6,58) {$q$};
\node[font=\small] at (122.6,8) {(d)};
\draw[ipefat,draw=pwLateral] (188.6,30)--(228.6,58);
\draw[ipeheavier] (228.6,58)--(240.6,68);
\draw[ipeheavier] (240.6,68)--(252.6,78);
\draw[ipeheavier] (240.6,68)--(250.2,65.1);
\draw[ipeheavier] (228.6,58)--(225.5,68.5);
\node[pwpole] at (188.6,30) {};
\node[pwbase] at (228.6,58) {};
\node[pwv] at (240.6,68) {};
\node[pwv] at (252.6,78) {};
\node[pwv,minimum size=2.8bp] at (250.2,65.1) {};
\node[pwv,minimum size=2.8bp] at (225.5,68.5) {};
\node[font=\small,below=2.5bp] at (188.6,30) {$p_i$};
\node[font=\small,below right=2.5bp] at (228.6,58) {$q$};
\node[font=\small] at (220.6,8) {(e)};
\draw[ipefat,draw=pwLateral] (298.6,30)--(338.6,58);
\draw[ipefat,draw=pwLateral] (298.6,30)--(311.8,53.8);
\draw[ipefat,draw=pwLateral] (311.8,53.8)--(338.6,58);
\draw[ipefat,draw=pwLateral] (298.6,30)--(325.5,34.2);
\draw[ipefat,draw=pwLateral] (325.5,34.2)--(338.6,58);
\draw[ipeheavier] (338.6,58)--(343.3,68);
\draw[ipeheavier] (338.6,58)--(334,68);
\node[pwpole] at (298.6,30) {};
\node[pwbase] at (338.6,58) {};
\node[pwv] at (311.8,53.8) {};
\node[pwv] at (325.5,34.2) {};
\node[pwv,minimum size=2.8bp] at (343.3,68) {};
\node[pwv,minimum size=2.8bp] at (334,68) {};
\node[font=\small,below=2.5bp] at (298.6,30) {$p_i$};
\node[font=\small,below right=2.5bp] at (338.6,58) {$q$};
\node[font=\small] at (321,8) {(f)};}
\pwdeffig{bulbobjects}{%
\useasboundingbox (-78,-93) rectangle (508,95);
\fill[pwPencilFill] (0,0)--(40,22)--(75,45)--(115,45)--(65,10)--cycle;
\fill[pwZone] (160,45)--(185,-45)--(160,-45)--(135,-45)--(110,-45)--cycle;
\fill[pwZone] (181,0)--(160,45)--(215,45)--(235,-45)--(185,-45)--cycle;
\fill[pwZone] (215,45)--(260,45)--(235,-45)--(232,0)--cycle;
\begin{scope}[transparency group,opacity=0.75]\draw[line width=9bp,line cap=round,line join=round,draw=pwPencilFill] (75,45)--(75,62);\end{scope}
\begin{scope}[transparency group,opacity=0.75]\draw[line width=9bp,line cap=round,line join=round,draw=pwDoor] (0,0)--(30,45) (30,45)--(30,62) (30,62)--(30,79);\end{scope}
\begin{scope}[transparency group,opacity=0.75]\draw[line width=9bp,line cap=round,line join=round,draw=pwDoor] (330,0)--(270,-45) (330,0)--(300,-45) (300,-45)--(270,-45) (270,-45)--(270,-62) (270,-62)--(270,-79);\end{scope}
\begin{scope}[transparency group,opacity=0.75]\draw[line width=9bp,line cap=round,line join=round,draw=pwDoor] (330,0)--(380,38) (380,38)--(430,0) (380,38)--(366,56) (366,56)--(352,74) (366,56)--(380,70) (380,38)--(394,56) (394,56)--(408,74);\end{scope}
\begin{scope}[transparency group,opacity=0.75]\draw[line width=9bp,line cap=round,line join=round,draw=pwDoorTrivial] (0,0)--(30,-45) (30,-45)--(30,-62);\end{scope}
\begin{scope}[transparency group,opacity=0.75]\draw[line width=9bp,line cap=round,line join=round,draw=pwDoorTrivial] (300,45)--(330,0) (300,45)--(300,62);\end{scope}
\begin{scope}[transparency group,opacity=0.75]\draw[line width=9bp,line cap=round,line join=round,draw=pwDoorTrivial] (330,0)--(360,-38) (360,-38)--(360,-55) (430,0)--(400,-38) (400,-38)--(360,-38);\end{scope}
\draw[ipefat] (30,45)--(75,45);
\draw[ipefat] (75,45)--(115,45);
\draw[ipefat] (115,45)--(160,45);
\draw[ipefat] (160,45)--(215,45);
\draw[ipefat] (215,45)--(260,45);
\draw[ipefat] (260,45)--(300,45);
\draw[ipefat] (30,-45)--(110,-45);
\draw[ipefat] (110,-45)--(135,-45);
\draw[ipefat] (135,-45)--(160,-45);
\draw[ipefat] (160,-45)--(185,-45);
\draw[ipefat] (185,-45)--(235,-45);
\draw[ipefat] (235,-45)--(270,-45);
\draw[ipefat,draw=pwLateral] (0,0)--(30,45);
\draw[ipefat,draw=pwLateral] (300,45)--(330,0);
\draw[ipefat,draw=pwLateral] (0,0)--(30,-45);
\draw[ipefat,draw=pwLateral] (270,-45)--(300,-45);
\draw[ipefat,draw=pwLateral] (300,-45)--(330,0);
\draw[ipefat,draw=pwLateral] (330,0)--(270,-45);
\draw[ipeheavier] (30,45)--(30,62);
\draw[ipeheavier] (30,62)--(30,79);
\draw[ipeheavier] (75,45)--(75,62);
\draw[ipeheavier] (160,-45)--(160,-62);
\draw[ipeheavier] (30,-45)--(30,-62);
\draw[ipeheavier] (300,45)--(300,62);
\draw[ipeheavier] (270,-45)--(270,-62);
\draw[ipeheavier] (270,-62)--(270,-79);
\draw[ipefat,draw=pwPencil] (0,0)--(40,22);
\draw[ipefat,draw=pwPencil] (40,22)--(75,45);
\draw[ipefat,draw=pwPencil] (0,0)--(115,45);
\draw[ipefat,draw=pwPencil] (0,0)--(65,10);
\draw[ipefat,draw=pwPencil] (65,10)--(115,45);
\draw[ipefat,draw=pwCross] (160,45)--(110,-45);
\draw[ipefat,draw=pwCross] (160,45)--(185,-45);
\draw[ipefat,draw=pwCross] (215,45)--(235,-45);
\draw[ipefat,draw=pwCross] (260,45)--(235,-45);
\draw[ipefat,draw=pwCross] (160,45)--(181,0);
\draw[ipefat,draw=pwCross] (181,0)--(185,-45);
\draw[ipefat,draw=pwCross] (215,45)--(232,0);
\draw[ipefat,draw=pwCross] (232,0)--(235,-45);
\draw[ipefat,draw=pwLateral] (330,0)--(380,38);
\draw[ipefat,draw=pwLateral] (380,38)--(430,0);
\draw[ipefat,draw=pwLateral] (330,0)--(360,-38);
\draw[ipefat,draw=pwLateral] (430,0)--(400,-38);
\draw[ipefat,draw=pwLateral] (400,-38)--(360,-38);
\draw[ipeheavier] (380,38)--(366,56);
\draw[ipeheavier] (366,56)--(352,74);
\draw[ipeheavier] (380,38)--(394,56);
\draw[ipeheavier] (394,56)--(408,74);
\draw[ipeheavier] (366,56)--(380,70);
\draw[ipeheavier] (360,-38)--(360,-55);
\draw[ipeheavier,draw=pwStem] (-28,24)--(-46,0);
\draw[ipeheavier,draw=pwStem] (-46,0)--(-28,-24);
\draw[ipeheavier,draw=pwStem] (-46,0)--(-64,0);
\draw[ipeheavier,draw=pwStem] (0,0)--(-28,24);
\draw[ipeheavier,draw=pwStem] (0,0)--(-28,-24);
\draw[ipeheavier,draw=pwStem] (0,0)--(-10,-32);
\draw[ipeheavier,draw=pwStem] (330,0)--(330,22);
\draw[ipeheavier,draw=pwStem] (330,22)--(330,42);
\draw[ipeheavier,draw=pwStem] (458,24)--(476,0);
\draw[ipeheavier,draw=pwStem] (476,0)--(458,-24);
\draw[ipeheavier,draw=pwStem] (476,0)--(494,0);
\draw[ipeheavier,draw=pwStem] (430,0)--(458,24);
\draw[ipeheavier,draw=pwStem] (430,0)--(458,-24);
\node[pwpole] at (0,0) {};
\node[pwpole] at (330,0) {};
\node[pwpole] at (430,0) {};
\node[pwbase] at (30,45) {};
\node[pwv] at (75,45) {};
\node[pwv] at (115,45) {};
\node[pwv] at (160,45) {};
\node[pwv] at (215,45) {};
\node[pwv] at (260,45) {};
\node[pwbase] at (300,45) {};
\node[pwbase] at (30,-45) {};
\node[pwv] at (110,-45) {};
\node[pwv] at (135,-45) {};
\node[pwv] at (160,-45) {};
\node[pwv] at (185,-45) {};
\node[pwv] at (235,-45) {};
\node[pwbase] at (270,-45) {};
\node[pwv] at (300,-45) {};
\node[pwv] at (30,62) {};
\node[pwv] at (30,79) {};
\node[pwv] at (40,22) {};
\node[pwv] at (65,10) {};
\node[pwv,minimum size=2.8bp] at (75,62) {};
\node[pwv] at (181,0) {};
\node[pwv] at (232,0) {};
\node[pwv,minimum size=2.8bp] at (160,-62) {};
\node[pwv,minimum size=2.8bp] at (30,-62) {};
\node[pwv,minimum size=2.8bp] at (300,62) {};
\node[pwv] at (270,-62) {};
\node[pwv] at (270,-79) {};
\node[pwbase] at (380,38) {};
\node[pwv] at (366,56) {};
\node[pwv] at (352,74) {};
\node[pwv,minimum size=2.8bp] at (380,70) {};
\node[pwv] at (394,56) {};
\node[pwv] at (408,74) {};
\node[pwbase] at (360,-38) {};
\node[pwv] at (400,-38) {};
\node[pwv,minimum size=2.8bp] at (360,-55) {};
\node[pwv,fill=pwStem] at (-28,24) {};
\node[pwv,fill=pwStem] at (-46,0) {};
\node[pwv,fill=pwStem] at (-28,-24) {};
\node[pwv,fill=pwStem] at (-64,0) {};
\node[pwv,fill=pwStem] at (-10,-32) {};
\node[pwv,fill=pwStem] at (330,22) {};
\node[pwv,fill=pwStem] at (330,42) {};
\node[pwv,fill=pwStem] at (458,24) {};
\node[pwv,fill=pwStem] at (476,0) {};
\node[pwv,fill=pwStem] at (458,-24) {};
\node[pwv,fill=pwStem] at (494,0) {};
\node[font=\small,below left=2.5bp] at (0,0) {$p_1$};
\node[font=\small,below=4bp] at (330,0) {$p_2$};
\node[font=\small,below right=2.5bp] at (430,0) {$p_3$};
\node[font=\small] at (92,4) {$\genf{P}$};
\node[font=\small] at (14,70) {$\genf{D}_1^*$};
\node[font=\small] at (44,72) {$\genf{R}_2$};
\node[font=\small] at (14,-62) {$\genf{D}_0$};
\node[font=\small] at (316,62) {$\genf{D}_0$};
\node[font=\small] at (292,-74) {$\genf{D}_2^*$};
\node[font=\small] at (132,-60) {$\genf{S}_2$};
\node[font=\small] at (152,-14) {$\triangledown$};
\node[font=\small] at (198,0) {$\square$};
\node[font=\small] at (242,24) {$\triangleup$};
\node[font=\small] at (380,88) {$\genf{Z}^*$};
\node[font=\small] at (-42,40) {$\genf{W}$};
\node[font=\small] at (482,34) {$\genf{T}$};
\node[font=\small] at (494,-16) {$\genf{J}$};}
\pwdeffig{approach}{%
\useasboundingbox (0,0) rectangle (404,116);
\fill[pwBulbBlock,fill opacity=0.3] (68,62)--(86,82)--(114,87)--(142,82)--(160,62)--(142,42)--(114,37)--(86,42)--cycle;
\fill[pwBulbBlock,fill opacity=0.3] (160,62)--(180,82)--(220,82)--(240,62)--(220,42)--(180,42)--cycle;
\fill[pwBulbBlock,fill opacity=0.3] (280,62)--(294,82)--(322,88)--(350,82)--(364,62)--(322,40)--cycle;
\begin{scope}[transparency group,opacity=0.3]
\draw[pwBulbBlock,line width=8bp,line cap=round,line join=round] (240,62)--(280,62);
\end{scope}
\begin{scope}[transparency group,opacity=0.15]
\draw[pwBulbBlock,line width=7bp,line cap=round,line join=round] (86,82)--(80,96) (114,37)--(114,23) (142,82)--(149,96) (149,96)--(157,108) (180,82)--(176,96) (220,42)--(224,28) (322,40)--(322,26) (350,82)--(356,96) (356,96)--(364,108);
\end{scope}
\begin{scope}[transparency group,opacity=0.3]
\fill[pwStemPole] (280,62)--(273,45)--(287,45)--cycle;
\draw[pwStemPole,line width=9bp,line cap=round,line join=round] (68,62)--(68,45) (68,45)--(61,32) (68,45)--(75,32) (160,62)--(160,45) (160,45)--(151,32) (160,45)--(160,30) (160,45)--(169,32) (280,62)--(273,45) (280,62)--(287,45) (273,45)--(287,45) (287,45)--(293,31) (364,62)--(377,74) (377,74)--(390,84) (364,62)--(379,62) (379,62)--(395,62) (364,62)--(377,50) (377,50)--(390,40);
\end{scope}
\begin{scope}[transparency group,opacity=0.5]
\fill[pwAttach] (68,62)--(54,77)--(40,62)--cycle;
\draw[pwAttach,line width=9bp,line cap=round,line join=round] (68,62)--(54,77) (54,77)--(40,62) (40,62)--(68,62) (54,77)--(50,91) (40,62)--(26,72) (26,72)--(12,80) (40,62)--(26,52) (26,52)--(12,44);
\end{scope}
\draw[ipeheavier] (86,82)--(80,96);
\draw[ipeheavier] (114,37)--(114,23);
\draw[ipeheavier] (142,82)--(149,96);
\draw[ipeheavier] (149,96)--(157,108);
\draw[ipeheavier] (180,82)--(176,96);
\draw[ipeheavier] (220,42)--(224,28);
\draw[ipeheavier] (322,40)--(322,26);
\draw[ipeheavier] (350,82)--(356,96);
\draw[ipeheavier] (356,96)--(364,108);
\draw[ipeheavier] (68,62)--(68,45);
\draw[ipeheavier] (68,45)--(61,32);
\draw[ipeheavier] (68,45)--(75,32);
\draw[ipeheavier] (160,62)--(160,45);
\draw[ipeheavier] (160,45)--(151,32);
\draw[ipeheavier] (160,45)--(160,30);
\draw[ipeheavier] (160,45)--(169,32);
\draw[ipeheavier] (280,62)--(273,45);
\draw[ipeheavier] (280,62)--(287,45);
\draw[ipeheavier] (273,45)--(287,45);
\draw[ipeheavier] (287,45)--(293,31);
\draw[ipeheavier] (364,62)--(377,74);
\draw[ipeheavier] (377,74)--(390,84);
\draw[ipeheavier] (364,62)--(379,62);
\draw[ipeheavier] (379,62)--(395,62);
\draw[ipeheavier] (364,62)--(377,50);
\draw[ipeheavier] (377,50)--(390,40);
\draw[ipeheavier] (68,62)--(54,77);
\draw[ipeheavier] (54,77)--(40,62);
\draw[ipeheavier] (40,62)--(68,62);
\draw[ipeheavier] (54,77)--(50,91);
\draw[ipeheavier] (40,62)--(26,72);
\draw[ipeheavier] (26,72)--(12,80);
\draw[ipeheavier] (40,62)--(26,52);
\draw[ipeheavier] (26,52)--(12,44);
\draw[ipefat] (68,62)--(86,82);
\draw[ipefat] (86,82)--(114,87);
\draw[ipefat] (114,87)--(142,82);
\draw[ipefat] (142,82)--(160,62);
\draw[ipefat] (68,62)--(86,42);
\draw[ipefat] (86,42)--(114,37);
\draw[ipefat] (114,37)--(142,42);
\draw[ipefat] (142,42)--(160,62);
\draw[ipefat] (160,62)--(180,82);
\draw[ipefat] (180,82)--(220,82);
\draw[ipefat] (220,82)--(240,62);
\draw[ipefat] (160,62)--(180,42);
\draw[ipefat] (180,42)--(220,42);
\draw[ipefat] (220,42)--(240,62);
\draw[ipefat] (280,62)--(294,82);
\draw[ipefat] (294,82)--(322,88);
\draw[ipefat] (322,88)--(350,82);
\draw[ipefat] (350,82)--(364,62);
\draw[ipefat] (280,62)--(322,40);
\draw[ipefat] (322,40)--(364,62);
\draw[ipefat] (240,62)--(280,62);
\draw[ipefat,draw=pwCross] (114,87)--(114,37);
\draw[ipefat,draw=pwHoriz] (160,62)--(200,62);
\draw[ipefat,draw=pwHoriz] (200,62)--(240,62);
\draw[ipefat,draw=pwPencil] (280,62)--(322,88);
\node[pwv,minimum size=2.8bp] at (54,77) {};
\node[pwv,minimum size=2.8bp] at (50,91) {};
\node[pwv,minimum size=2.8bp] at (26,72) {};
\node[pwv,minimum size=2.8bp] at (12,80) {};
\node[pwv,minimum size=2.8bp] at (26,52) {};
\node[pwv,minimum size=2.8bp] at (12,44) {};
\node[pwv,minimum size=2.8bp] at (68,45) {};
\node[pwv,minimum size=2.8bp] at (61,32) {};
\node[pwv,minimum size=2.8bp] at (75,32) {};
\node[pwv,minimum size=2.8bp] at (86,82) {};
\node[pwv] at (114,87) {};
\node[pwv,minimum size=2.8bp] at (142,82) {};
\node[pwv] at (86,42) {};
\node[pwv,minimum size=2.8bp] at (114,37) {};
\node[pwv] at (142,42) {};
\node[pwv,minimum size=2.8bp] at (80,96) {};
\node[pwv,minimum size=2.8bp] at (114,23) {};
\node[pwv,minimum size=2.8bp] at (149,96) {};
\node[pwv,minimum size=2.8bp] at (157,108) {};
\node[pwv,minimum size=2.8bp] at (160,45) {};
\node[pwv,minimum size=2.8bp] at (151,32) {};
\node[pwv,minimum size=2.8bp] at (160,30) {};
\node[pwv,minimum size=2.8bp] at (169,32) {};
\node[pwv,minimum size=2.8bp] at (180,82) {};
\node[pwv] at (220,82) {};
\node[pwv] at (180,42) {};
\node[pwv,minimum size=2.8bp] at (220,42) {};
\node[pwv] at (200,62) {};
\node[pwv,minimum size=2.8bp] at (176,96) {};
\node[pwv,minimum size=2.8bp] at (224,28) {};
\node[pwv,minimum size=2.8bp] at (273,45) {};
\node[pwv,minimum size=2.8bp] at (287,45) {};
\node[pwv,minimum size=2.8bp] at (293,31) {};
\node[pwv] at (294,82) {};
\node[pwv] at (322,88) {};
\node[pwv,minimum size=2.8bp] at (350,82) {};
\node[pwv,minimum size=2.8bp] at (322,40) {};
\node[pwv,minimum size=2.8bp] at (322,26) {};
\node[pwv,minimum size=2.8bp] at (356,96) {};
\node[pwv,minimum size=2.8bp] at (364,108) {};
\node[pwv,minimum size=2.8bp] at (377,74) {};
\node[pwv,minimum size=2.8bp] at (390,84) {};
\node[pwv,minimum size=2.8bp] at (379,62) {};
\node[pwv,minimum size=2.8bp] at (395,62) {};
\node[pwv,minimum size=2.8bp] at (377,50) {};
\node[pwv,minimum size=2.8bp] at (390,40) {};
\node[pwmark] at (40,62) {};
\node[pwpole] at (68,62) {};
\node[pwpole] at (160,62) {};
\node[pwpole] at (240,62) {};
\node[pwpole] at (280,62) {};
\node[pwpole] at (364,62) {};
\node[font=\small,above=3bp] at (68,62) {$p_{1}$};
\node[font=\small,above=3bp] at (160,62) {$p_{2}$};
\node[font=\small,above=3bp] at (240,62) {$p_{3}$};
\node[font=\small,above=3bp] at (280,62) {$p_{4}$};
\node[font=\small,above=3bp] at (364,62) {$p_{5}$};
\node[font=\small,below=3bp] at (40,62) {$t$};
\node[font=\small] at (46,8) {$E_{1}$};
\node[font=\small] at (114,8) {$B_{1}$};
\node[font=\small] at (160,8) {$T_{2}$};
\node[font=\small] at (200,8) {$B_{2}$};
\node[font=\small] at (240,8) {$T_{3}$};
\node[font=\small] at (260,8) {$B_{3}$};
\node[font=\small] at (280,8) {$T_{4}$};
\node[font=\small] at (322,8) {$B_{4}$};
\node[font=\small] at (384,8) {$E_{5}$};
}

\begin{document}
	
	\maketitle
	\begin{abstract}
\noindent We obtain asymptotic estimates for the number of graphs of pathwidth at most two with $n$ vertices.
For labeled graphs, the numbers of connected graphs and of all graphs are asymptotically $c\,\gamma^{n}n!$ and $a\,n^{-3/4}e^{b\sqrt{n}}\gamma^{n}n!$, respectively; for unlabeled graphs, they are asymptotically $c_{u}\gamma_{u}^{n}$ and $a_{u}n^{-3/4}e^{b_{u}\sqrt{n}}\gamma_{u}^{n}$.
Here $a,b,c,a_{u},b_{u},c_{u}>0$, $b=2\sqrt{c}$, $b_{u}=2\sqrt{c_{u}}$, $\gamma\approx5.68479$ and $\gamma_{u}\approx5.88403$.

We use the 110 minor-obstructions of the class, found by Kinnersley and Langston (1994), to describe its connected graphs.
We show that a connected graph of pathwidth at most two with at least one \emph{bulb} is a sequence of bulbs and \emph{stems}, with an \emph{end} at each extremity, and that the connected graphs without bulbs are negligible.
Here a stem is a connected graph with one root whose removal leaves a forest of caterpillars, bulbs are certain graphs with two roots, called poles, and an end consists of a stem and an \emph{extremal attachment}.
Hence $\gamma=1/\rho$, where $\rho\approx0.17591$ is the smallest positive root of $\mathsf{W}(x)\mathsf{B}(x)=1$, and $\mathsf{W}(x)$ and $\mathsf{B}(x)$ are the exponential generating functions of stems and of bulbs; $\gamma_{u}$ is obtained in the same way from unlabeled stems and bulbs.
We do not classify extremal attachments.
Upper bounds on their number are enough to determine $\gamma$ and $\gamma_{u}$, but the other constants depend on the ends, and we do not compute them.

A large part of the paper is a complete classification of bulbs, also based on the minor-obstructions.
It gives $\mathsf{B}(x)$ as an explicit rational function of $x$ and $e^{x}$, and the generating function of unlabeled bulbs as an explicit rational function of $x$; the coefficients of both agree with the numbers of small bulbs found by exhaustive computer search.

We also prove normal limit laws for the number of edges and for the number of bulbs of a graph chosen uniformly at random among the graphs of pathwidth at most two with $n$ vertices, for connected graphs and for all graphs, labeled and unlabeled.
For example, if the graph is uniformly chosen among all graphs, the expected number of edges is $\mu_{Y}n+O(\sqrt{n})$ in the labeled case and $\mu_{Y,u}n+O(\sqrt{n})$ in the unlabeled case, with $\mu_{Y}\approx1.5116$ and $\mu_{Y,u}\approx1.5079$.
	\end{abstract}

\\


\newpage
\phantomsection\label{sec:table_of_contents}
\tableofcontents
\newpage

\section{Introduction}

This paper counts the graphs of pathwidth at most two.
We give asymptotic formulas for the number of labeled and of unlabeled graphs of this class with $n$ vertices, for connected graphs and for all graphs, and normal limit laws for their number of edges and for their number of bulbs.
The proofs combine the list of the 110 minor-obstructions of the class with analytic combinatorics: the minor-obstructions give a decomposition of the connected graphs into simpler pieces, and the generating functions of these pieces give the asymptotic formulas.
\autoref{sec:minor_closed_enumeration} compares the class with other minor-closed classes whose enumeration is known, \autoref{sec:main_results} states the results, and \autoref{sec:approach} describes the proofs and the organization of the paper.  

\subsection{Minor-closed classes and enumeration}\label{sec:minor_closed_enumeration}

A graph $H$ is a \emph{minor} of a graph $G$ if $H$ can be obtained from $G$ by deleting vertices and edges and by contracting edges.
A graph class is \emph{minor-closed} if it contains every minor of each of its graphs.
A minor-closed class is described by its \emph{minor-obstructions}, also called \emph{excluded minors}: the minor-minimal graphs that do not belong to the class.
The theorem of Robertson and Seymour~\cite{RobertsonSXX} implies that every minor-closed class has a finite set of minor-obstructions.
For example, the minor-obstructions are $K_{5}$ and $K_{3,3}$ for the planar graphs, $K_{4}$ for the series-parallel graphs, and $K_{4}$ and $K_{2,3}$ for the outerplanar graphs; see~\cite{Diestel17grap}.

The finite set of minor-obstructions does not give, by itself, a generating function or an asymptotic formula for the number of graphs in the class.
Asymptotic formulas are known for several minor-closed classes: series-parallel and outerplanar graphs~\cite{BGKN07}, planar graphs~\cite{GN09}, graphs of fixed genus~\cite{CFGMN11}, and classes specified through their 3-connected components~\cite{GNR13}.
For the graphs of genus at most $g$, with $g\geq1$, and for the graphs of pathwidth at most two, some minor-obstructions are not 2-connected: two graphs of the class glued at a vertex can give a graph that is not in the class.
For treewidth at most $k$, two graphs of the class glued at a vertex give a graph of the class.

Treewidth and pathwidth are minor-monotone parameters, so, for every $k$, the graphs of treewidth at most $k$ and the graphs of pathwidth at most $k$ form minor-closed classes.
Graphs of treewidth at most one are forests, graphs of pathwidth at most one are forests of caterpillars, and graphs of treewidth at most two are series-parallel graphs; these three classes are enumerated in~\cite{Noy15,BM-Weller14,BGKN07}.
The number of labeled graphs of pathwidth at most one with $n$ vertices is asymptotically
\[
a_{1}\,n^{-3/4}e^{b_{1}\sqrt{n}}\gamma_{1}^{n}\,n!,
\]
where $a_{1},b_{1}>0$, $\gamma_{1}=1/\xi\approx1.76322$, and $\xi\approx0.56714$ is the positive root of $xe^{x}=1$~\cite{BM-Weller14}.
The number of labeled series-parallel graphs with $n$ vertices is asymptotically
\[
d\,n^{-5/2}\delta^{n}\,n!,
\]
where $d>0$ and $\delta\approx9.0733$~\cite{BGKN07}.

For every fixed $k\geq2$, Baste, Noy, and Sau give lower and upper bounds for the number of labeled graphs of treewidth at most $k$, with corresponding bounds for pathwidth at most $k$~\cite{BasteNS18}.
For every fixed $k$, the paper~\cite{ZouEtAl26} gives algorithms that count exactly and sample uniformly at random the labeled graphs of treewidth at most $k$ with $n$ vertices, in time polynomial in $n$. These algorithms also apply to the graphs of treewidth at most $k$ that satisfy a given property expressible in monadic second-order logic.
We know of no earlier asymptotic formula for the number of graphs of pathwidth at most two, and of no asymptotic formula for the number of graphs of treewidth at most three.
We give asymptotic formulas and limit laws for the graphs of pathwidth at most two.

Kinnersley and Langston~\cite{KinnersleyL94} found the minor-obstructions of the class of graphs of pathwidth at most two; there are 110 of them (\autoref{prop:pw2_obstructions}).
We use this list in the structural analysis: to exclude a configuration, we show that every graph that contains it contains one of the 110 minor-obstructions as a minor.

Barát, Hajnal, Lin, and Yang~\cite{BaratHLY12} describe the graphs of pathwidth at most two through their blocks.
They prove that a 2-connected graph has pathwidth at most two if and only if it is a \emph{track}, that is, it consists of two vertex-disjoint paths $P$ and $Q$ and of edges and paths of length two between $P$ and $Q$, no two of which cross, one of them joining the first vertices of $P$ and $Q$ and one joining their last vertices.
Equivalently, the graph contains as a minor none of three of the 110 minor-obstructions: $K_{4}$, the graph that consists of three paths of length three that have only their two endpoints in common, and the graph obtained from a triangle by adding, for each edge of the triangle, a new vertex adjacent to both endpoints of this edge.
They also characterize the 2-edge-connected graphs of pathwidth at most two, by excluded minors and by the way their blocks are glued along a path, and they outline the proof of a description of the same kind for all connected graphs of pathwidth at most two, in which trees are also glued to the blocks.
As they note, the order of the blocks and the division of the trees into parts are not determined by the graph in this description.
Our decomposition into bulbs, stems and ends (\autoref{th:structure}) is proved in full from the 110 minor-obstructions, and the graph determines its pieces and their order, up to reversal, as the counting requires.

\subsection{Main results}\label{sec:main_results}

Let $\Gcal$ be the class of graphs of pathwidth at most two, and let $\Ccal$ be the class of connected graphs in $\Gcal$.
The first theorem gives the asymptotic number of connected labeled graphs and of all labeled graphs of pathwidth at most two with $n$ vertices.
The \emph{growth constant} of a class of labeled graphs is the limit of $(g_{n}/n!)^{1/n}$ when $n\to\infty$, if this limit exists, where $g_{n}$ is the number of graphs of the class with $n$ vertices; for a class of unlabeled graphs, it is the limit of $g_{n}^{1/n}$.
In both cases of the theorem, the growth constant is $\gamma=1/\rho$, where $\rho$ is the smallest positive root of an explicit equation.

\begin{theorem}\label{th:labelled_asymptotics}
	The number of connected labeled graphs of pathwidth at most two with $n$ vertices is asymptotically
	\[
	c\cdot \gamma^n n!,
	\]
	where $c>0$, $\gamma = 1/\rho \approx 5.68479$, and $\rho \approx 0.17591$ is the smallest positive root of an equation of the form $xe^{f(x,e^x)}=g(x,e^x)$, where $f$ and $g$ are explicit rational functions in $x$ and $e^x$.

	The number of arbitrary labeled graphs of pathwidth at most two with $n$ vertices is asymptotically
	\begin{equation}\label{eq:all_labelled_asymptotics}
	a \cdot n^{-3/4} e^{b\sqrt{n}} \gamma^n n!,
	\end{equation}
	where $a,b$ are positive constants, and $b=2\sqrt{c}$.
\end{theorem}

The second theorem gives the same estimates for unlabeled graphs, with a growth constant $\gamma_{u}$ obtained in the same way from an equation in $x$.

\begin{theorem}\label{th:unlabelled_asymptotics}
	The number of connected unlabeled graphs of pathwidth at most two with $n$ vertices is asymptotically
	\[
	c_u\cdot (\gamma_u)^n ,
	\]
	where $c_u>0$, $\gamma_u = 1/\rho_u \approx 5.88403$, and $\rho_u \approx 0.16995$ is the smallest positive root of an equation of the form $x\exp\bigl(\sum_{i\geq1}f(x^{i})/i\bigr)=g(x)$, where $f$ and $g$ are explicit rational functions in $x$.

	The number of arbitrary unlabeled graphs of pathwidth at most two with $n$ vertices is asymptotically
	\begin{equation}\label{eq:all_unlabelled_asymptotics}
	a_u \cdot n^{-3/4} e^{b_u\sqrt{n}} (\gamma_u)^n,
	\end{equation}
	where $a_u,b_u$ are positive constants, and $b_u=2\sqrt{c_u}$.
\end{theorem}

We have $\gamma<\gamma_{u}$.
In \autoref{sec:concluding_remarks} we deduce from this inequality that, with probability tending to $1$, a graph chosen uniformly at random among the unlabeled graphs of pathwidth at most two with $n$ vertices has more than $1.017^{n}$ automorphisms.

In both theorems, the generating function of the connected graphs has a simple pole at its radius of convergence, $\rho$ or $\rho_{u}$.
By the exponential formula, this pole gives the factor $n^{-3/4}e^{b\sqrt{n}}$, with $b=2\sqrt{c}$, in the number of all labeled graphs (\autoref{prop:set_of_simple_pole}); the same holds for the graphs of pathwidth at most one. For unlabeled graphs, a graph is a multiset of connected graphs, and the pole gives in the same way the factor $n^{-3/4}e^{b_{u}\sqrt{n}}$, with $b_{u}=2\sqrt{c_{u}}$.
For series-parallel graphs \cite{BGKN07}, the dominant singularity of the generating functions is of type $(1-x/\rho)^{3/2}$, which gives the factor $n^{-5/2}$.

\autoref{tab:labelled_growth_constants} and \autoref{tab:unlabelled_growth_constants} give the growth constants of the classes of graphs of pathwidth at most $k$ and of treewidth at most $k$, for $k\in\{1,2,3\}$.

\begin{table}[H]
\renewcommand{\arraystretch}{1.2}
\begin{center}
\begin{tabular}{|l|l|l|l|}
\hline
 Class $\backslash$ Width  & 1 & 2 & 3 \\
\hline
Pathwidth &   1.76322  (forests of caterpillars \cite{BM-Weller14}) &  5.68479   (this paper) & Open\\
Treewidth &  $e \approx 2.71828$ (forests) & 9.0733 (series-parallel \cite{BGKN07}) & Open\\
\hline
\end{tabular}
\end{center}
\caption{Growth constants of the classes of labeled graphs of pathwidth at most $k$ and of treewidth at most $k$, for $k\in\{1,2,3\}$.}
\label{tab:labelled_growth_constants}
\end{table}

\begin{table}[H]
\renewcommand{\arraystretch}{1.2}
\begin{center}
\begin{tabular}{|l|l|l|l|}
\hline
 Class $\backslash$ Width & 1 & 2 & 3 \\
\hline
Pathwidth &  2 (forests of caterpillars \cite{HararyS73numb}) & $ 5.88403$  (this paper) & Open\\
Treewidth & 2.95577  (forests \cite{Otter}) & 9.38527 (series-parallel \cite{DFKKR11}) & Open\\
\hline
\end{tabular}
\end{center}
\caption{Growth constants of the classes of unlabeled graphs of pathwidth at most $k$ and of treewidth at most $k$, for $k\in\{1,2,3\}$. Forests of caterpillars and forests have the growth constants of caterpillars \cite{HararyS73numb} and of trees \cite{Otter}: the generating function of the multisets of connected graphs of a class has the same radius of convergence as that of the connected graphs.}
\label{tab:unlabelled_growth_constants}
\end{table}

For width three, the apex construction gives lower bounds~\cite{BerNoWe10}.
If we add to a graph a new vertex adjacent to an arbitrary set of its vertices, the pathwidth and the treewidth increase by at most one.
If a minor-closed class of labeled graphs has a growth constant, then the graphs obtained in this way from the graphs of the class form a class whose growth constant is twice the growth constant of the original class.
For the labeled graphs of pathwidth at most three, the same construction gives $\liminf_{n\to\infty}(p_{n}/n!)^{1/n}\geq2\gamma\approx11.37$, where $p_{n}$ is the number of these graphs with $n$ vertices: a graph of pathwidth at most two with vertex set $[n]$ and a set of its vertices give a graph of pathwidth at most three with vertex set $[n+1]$, in which $n+1$ is adjacent to this set, so $p_{n+1}$ is at least $2^{n}$ times the number of labeled graphs of pathwidth at most two with $n$ vertices. The labeled graphs of treewidth at most three have a growth constant \cite{BerNoWe10}, as all their minor-obstructions are 2-connected, and it is at least $2\delta\approx18.15$.

We also prove normal limit laws for the number of edges and for the number of bulbs (introduced in \autoref{sec:approach} and defined in \autoref{sec:stems_poles_bulbs}) of a graph chosen uniformly at random among the graphs of pathwidth at most two with $n$ vertices, for connected graphs and for all graphs, labeled and unlabeled (\autoref{th:limit_laws_connected} and \autoref{th:limit_laws_all}).
For connected labeled graphs, the expectation and the variance of the number of edges are $\mu_{Y}n+O(1)$ and $\sigma_{Y}^{2}n+O(1)$, with $\mu_{Y}\approx1.5116$ and $\sigma_{Y}^{2}\approx0.2337$; for the number of bulbs, the constants are $\mu_{V}\approx0.0862$ and $\sigma_{V}^{2}\approx0.0838$.
We also compute these constants for unlabeled connected graphs.
For all graphs, the expectation has an additional term, $\kappa_{Y}\sqrt{n}$ for the edges and $\kappa_{V}\sqrt{n}$ for the bulbs. These terms come from the essential singularity of the generating function of all graphs, and the normal limit law holds after centering at $\mu_{Y}n+\kappa_{Y}\sqrt{n}$ and $\mu_{V}n+\kappa_{V}\sqrt{n}$.

\subsection{Our approach}\label{sec:approach}

The proofs have three parts.
First, we decompose every connected graph in $\Gcal$ that has at least one bulb into bulbs, stems and two ends (\autoref{sec:structure_of_graphs}).
Second, we classify the bulbs and compute their generating function (\autoref{sec:structure_of_bulbs} and \autoref{sec:exact_counting}).
Third, we deduce from the decomposition the generating function of the connected graphs with at least one bulb, and we study its singularities (\autoref{sec:graphs_with_bulbs}, \autoref{sec:asymptotic_enumeration} and \autoref{sec:limit_laws}).

\paragraph{Pathwidth at most one.}
We first recall the case of pathwidth at most one, as the decomposition for pathwidth at most two has the same form.
The connected graphs of pathwidth at most one are the caterpillars (\autoref{lem:pw1_caterpillars}).
A caterpillar whose spine has at least two vertices is determined by the sequence of its spine vertices, each with the set of its neighbors of degree one, and this sequence is unique up to reversal.
For labeled caterpillars, a spine vertex with the set of its neighbors of degree one has the exponential generating function $xe^{x}$, and the sequences of such pieces have the exponential generating function $1/(1-xe^{x})$.
This function has a simple pole at its radius of convergence, the positive root $\xi$ of $xe^{x}=1$, and the growth constant of the graphs of pathwidth at most one is $\gamma_{1}=1/\xi$ (\autoref{sec:minor_closed_enumeration}).
In a connected graph of pathwidth at most two with at least one bulb, the poles, defined below, correspond to the spine vertices, the stems at the poles correspond to the sets of neighbors of degree one, and the bulbs, each with two poles, correspond to the edges of the spine; in addition, the graph has an end at each of its two extremal poles.

\paragraph{Stems and bulbs.}
A \emph{1-graph} is a graph with one distinguished vertex, its \emph{root}, and a \emph{2-graph} is a graph with two distinguished vertices.
A \emph{stem} is a connected 1-graph $(H,v)$ such that $H-v$ is a forest of caterpillars; in \autoref{sec:structure_of_graphs}, it is called an abstract stem.
Let $G$ be a connected graph in $\Gcal$.
For a vertex $v$ of $G$, the \emph{stem of $G$ at $v$} is the 1-graph $(T,v)$, where $T$ is the subgraph of $G$ induced by $v$ and by the vertices of the connected components of $G-v$ that are caterpillars; this stem is \emph{trivial} if $T$ has the single vertex $v$.

Bulbs are defined from the blocks of $G$, that is, from its bridges and its maximal 2-connected subgraphs (\autoref{sec:stems_poles_bulbs}).
For a block $\overline{B}$ of $G$ and a vertex $v$ of $\overline{B}$, let ${F}_{G}(\overline{B},v)$ be the subgraph of $G$ induced by $v$ and by the vertices of the connected components of $G-v$ that contain no vertex of $\overline{B}$.
The vertex $v$ is an \emph{extreme} of $\overline{B}$ if the 1-graph $({F}_{G}(\overline{B},v),v)$ contains one of the graphs in the set
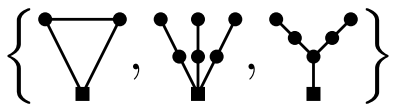
\[\left\{\dispgc{.6}{rroot1},\dispgc{.6}{rroot2},\dispgc{.6}{rroot3}\right\}\]
as a rooted minor (\autoref{sec:basic_concepts}), where the black square is the root.
By \autoref{obs:non_apex_member}, this holds if ${F}_{G}(\overline{B},v)$ is not a caterpillar, for instance if it contains a cycle.
A block of $G$ has at most two extremes (\autoref{lem:block_two_poles}).
Let $\overline{B}$ be a block of $G$ with exactly two extremes $p_{1}$ and $p_{2}$, and, if $\overline{B}$ is a bridge, suppose also that, for $i\in[2]$, the connected component of $G-p_{i}$ that contains $p_{3-i}$ is not a caterpillar.
The \emph{bulb} of $G$ with block $\overline{B}$ is the 2-graph $(B,p_{1},p_{2})$, where $B$ is the graph obtained from $\overline{B}$ by adding the graphs ${F}_{G}(\overline{B},v)$ for all vertices $v$ of $\overline{B}$ other than $p_{1}$ and $p_{2}$; the vertices $p_{1}$ and $p_{2}$ are the \emph{poles} of this bulb.
The bulb is \emph{trivial} if $\overline{B}$ is a bridge; then $B$ is this bridge.
A 2-graph is an \emph{abstract bulb} if it is a bulb of some connected graph in $\Gcal$; in this section, an abstract bulb is also called a bulb.

In a non-trivial bulb $(B,p_{1},p_{2})$, the block $\overline{B}$ is called the \emph{central block}.
It consists of a cycle $C$ through $p_{1}$ and $p_{2}$ and of paths of length one or two between vertices of $C$, called \emph{chords}; the endpoints of two chords do not alternate on $C$.
The other vertices of $B$ belong to \emph{implants}: rooted caterpillars or pairs of rooted caterpillars, attached to vertices of $C$ other than the poles.
Chords and implants satisfy further conditions, which ensure that the pathwidth is at most two.

\paragraph{The decomposition.}
Let $G$ be a connected graph in $\Gcal$ with $k\geq1$ bulbs.
By \autoref{lem:bulbs_sequence}, the bulbs of $G$ form a sequence $(B_{1},p_{1},p_{2}),\ldots,(B_{k},p_{k},p_{k+1})$, in which two consecutive bulbs have a common pole, and the poles $p_{1},\ldots,p_{k+1}$ are pairwise distinct.
The poles $p_{1}$ and $p_{k+1}$ are the \emph{extremal poles} of $G$, and the other poles are its \emph{internal poles}.
Let $2\leq i\leq k$.
The component of $G-p_{i}$ that contains $B_{i-1}-p_{i}$ and the component that contains $B_{i}-p_{i}$ are not caterpillars, and every other connected component of $G-p_{i}$ is a caterpillar (\autoref{lem:member_with_bulb} and \autoref{lem:attachments_form_stem}).
So the graph $T_{i}$ of the stem $(T_{i},p_{i})$ of $G$ at $p_{i}$ is the subgraph of $G$ induced by $p_{i}$ and by the vertices of all the connected components of $G-p_{i}$ other than these two.

Let $p$ be an extremal pole of $G$, and let $\overline{B}$ be the block of the bulb with pole $p$.
The \emph{end} of $G$ at $p$ is the 1-graph $(E,p)$, where $E={F}_{G}(\overline{B},p)$.
At most one connected component of $E-p$ is not a caterpillar (\autoref{lem:two_non_apex_members} and \autoref{lem:member_with_bulb}).
The \emph{extremal attachment} of $G$ at $p$ is the 1-graph $(A,p)$, where $A$ is the subgraph of $G$ induced by $p$ and by the vertices of this component; if all the connected components of $E-p$ are caterpillars, $A$ is the graph with the single vertex $p$, and the extremal attachment is \emph{trivial}.
So $E$ is the union of $A$ and of the graph of the stem of $G$ at $p$.
If the extremal attachment $(A,p)$ is not trivial, then $A$ is the union of the graph $B$ of an abstract bulb $(B,p,t)$, where $t$ is a vertex of $A$ other than $p$, and of the graph of the stem of $G$ at $t$ (\autoref{th:structure}(iii)); the vertex $t$ is a \emph{factorization vertex} of $(A,p)$.

By \autoref{th:structure}, $G$ is the union of the graphs of its bulbs $(B_{i},p_{i},p_{i+1})$, $i\in[k]$, of its stems $(T_{i},p_{i})$, $2\leq i\leq k$, at the internal poles, and of its ends $(E_{1},p_{1})$ and $(E_{k+1},p_{k+1})$, and every vertex that belongs to two of these pieces is a root of both.
Conversely, let $(B_{i},p_{i},p_{i+1})$, $i\in[k]$, be abstract bulbs, let $(T_{i},p_{i})$, $2\leq i\leq k$, be stems, and let $(E_{1},p_{1})$ and $(E_{k+1},p_{k+1})$ be ends of connected graphs in $\Gcal$.
If the poles are pairwise distinct, the pieces meet only in their roots, and an end next to a trivial bulb is not a caterpillar, then the union of these pieces is a connected graph in $\Gcal$ with $k$ bulbs (\autoref{lem:gluing}).
In addition, $G$ determines the pieces and their order, up to reversal: $G$ is the union of the pieces of exactly two sequences $(E_{1},B_{1},T_{2},B_{2},\ldots,T_{k},B_{k},E_{k+1})$, and each of them is the reverse of the other.
\autoref{fig:approach} shows a graph with four bulbs and its decomposition.

\begin{figure}[ht]
\begin{center}
\pwfigs{1.1}{approach}
\end{center}
\caption{A connected graph $G$ of pathwidth two with four bulbs, and its decomposition $(E_{1},\allowbreak B_{1},\allowbreak T_{2},\allowbreak B_{2},\allowbreak T_{3},\allowbreak B_{3},\allowbreak T_{4},\allowbreak B_{4},\allowbreak E_{5})$ of \autoref{th:structure}; the name of each piece is written below it.
The poles $p_{1},\ldots,p_{5}$ of $G$ are the white disks.
The central blocks of the non-trivial bulbs are shaded in \textcolor{pwBulbBlock}{purple}, and their implants are drawn with thin lines on a light purple background.
The bulb $B_{1}$ is a 2-bulb with a crossing chord (\textcolor{pwCross}{teal}), $B_{2}$ is a 3-bulb with a horizontal chord (\textcolor{pwHoriz}{dark purple}), $B_{3}$ is the trivial bulb, and $B_{4}$ is a 2-bulb with an up-chord (\textcolor{pwPencil}{rose}).
The stems are shaded in gray; the stem $T_{3}$ is trivial, and the graph of the stem $T_{4}$ contains a cycle.
The end $E_{1}$ consists of the stem of $G$ at $p_{1}$ (gray) and of the extremal attachment of $G$ at $p_{1}$ (\darkorange{orange}).
The white square $t$ is a factorization vertex of this extremal attachment: the extremal attachment is the union of an abstract bulb with poles $p_{1}$ and $t$ (a triangle with one implant) and of the stem of $G$ at $t$ (two paths of length two).
The extremal attachment of $G$ at $p_{5}$ is trivial, so $E_{5}$ is the stem of $G$ at $p_{5}$.}
\label{fig:approach}
\end{figure}

\paragraph{Graphs without bulbs.}
The connected graphs in $\Gcal$ without bulbs are negligible: their generating function has a larger radius of convergence than the generating function of the connected graphs with at least one bulb, for labeled and for unlabeled graphs (\autoref{lem:connected_with_bulbs}, \autoref{lem:graphs_without_bulbs_negligible}, \autoref{lem:unlabelled_connected_with_bulbs} and \autoref{lem:unlabelled_graphs_without_bulbs_negligible}).
The proof bounds the number of these graphs with $n$ vertices by the number of stems with $n$ vertices and the numbers of connected graphs in $\Gcal$ with one or two bulbs and $n+6$ vertices (\autoref{lem:bound_c0}).

\paragraph{Classification of bulbs.}
The main part of the paper is a complete classification of bulbs, based on the 110 minor-obstructions (\autoref{th:bulb_classification}).
A non-trivial bulb $(B,p_{1},p_{2})$ is a \emph{2-bulb} if the maximum number of internally vertex-disjoint $(p_{1},p_{2})$-paths in $B$ is two, and a \emph{3-bulb} if this number is at least three.
In \autoref{sec:structure_of_bulbs}, the cycle $C$ is the union of two internally vertex-disjoint $(p_{1},p_{2})$-paths $P_{\rm up}$ and $P_{\rm down}$ of $B$ such that $|P_{\rm up}|+|P_{\rm down}|$ is maximum.
A chord is \emph{horizontal} if its endpoints are $p_{1}$ and $p_{2}$; it is an \emph{up-chord} (a \emph{down-chord}) if its endpoints are in $P_{\rm up}$ (in $P_{\rm down}$) and one of them is not a pole; and it is a \emph{crossing chord} if one endpoint is an internal vertex of $P_{\rm up}$ and the other one is an internal vertex of $P_{\rm down}$.
Only 3-bulbs have horizontal chords, and every 3-bulb has one; only 2-bulbs have crossing chords (\autoref{sec:central_block}).
The 2-bulbs are divided according to whether they have a crossing chord.
Chords with the same endpoints form \emph{links}, and links and implants form the other objects of the classification, such as pencils, doors and sequences of locks, where a \emph{lock} is an implant that is a star rooted at its center, possibly without edges (\autoref{sec:structure_of_bulbs}).
An implant that is not a lock is attached to a vertex of $P_{\rm up}$ or of $P_{\rm down}$ at distance one or two from a pole on this path (\autoref{obs:implant_lock}).
In each case of the classification, a bulb is decomposed into these objects and a few objects defined in the case, and the generating functions of the objects are given in \autoref{tab:labelled_basic_gf}.
We also prove that a 2-graph $(B,p_{1},p_{2})$ is an abstract bulb if and only if either $B$ is the single edge $p_{1}p_{2}$, or $B$ is connected, $p_{1}$ and $p_{2}$ are not cut vertices of $B$, $p_{1}$ and $p_{2}$ belong to a common 2-connected block of $B$, and the graph obtained from $B$ by adding, for each pole, two new adjacent vertices that are both adjacent to this pole has pathwidth at most two (\autoref{lem:bulb_characterization}).
With this characterization we show that every structure counted in a case of the classification is a bulb of this case (\autoref{sec:bulbs_converse}).

\paragraph{Generating functions of bulbs.}
For each case of the classification we give the generating function, with $x$ marking the non-pole vertices and $y$ marking the edges, and a figure in which a color code shows the basic objects of \autoref{sec:basic_objects_gf}.
The sum of these generating functions and of $y$ (the trivial bulb) is the exponential generating function $\mathsf{B}(x,y)$ of bulbs, and $\mathsf{B}(x,1)$ is a rational function of $x$ and $e^{x}$.
The same cases, computed with ordinary generating functions of unlabeled objects in place of exponential generating functions, give the ordinary generating function $\mathsf{B}_{u}(x,y)$ of unlabeled bulbs; the eight cases whose exponential generating function contains a factor $\frac{1}{2}$ for the exchange of the names of the two $(p_{1},p_{2})$-paths of $C$ have other expressions (\autoref{lem:unlabelled_bulbs}). The function $\mathsf{B}_{u}(x,1)$ is a rational function of $x$.
The coefficients of $\mathsf{B}(x,1)$ and $\mathsf{B}_{u}(x,1)$ agree with the numbers, found by computer, of labeled bulbs with at most eight non-pole vertices and of unlabeled bulbs with at most seven non-pole vertices. These computations and the other computer checks are described in \autoref{sec:computer_checks}.

\paragraph{Generating functions of graphs.}
Let $\mathsf{W}(x)$ and $\mathsf{B}(x)=\mathsf{B}(x,1)$ be the exponential generating functions of stems and of bulbs; the poles are labeled in the stems and not in the bulbs.
As for caterpillars, a stem followed by a bulb has the generating function $\mathsf{W}(x)\mathsf{B}(x)$, and, in the generating function of the connected graphs with at least one bulb, the factor $1/(1-\mathsf{W}(x)\mathsf{B}(x))$ counts the sequences of stems and bulbs between the two ends (\autoref{lem:gf_equalities}).
The number $\rho$ of \autoref{th:labelled_asymptotics}, denoted by $\rho_{D}$ in \autoref{sec:asymptotic_enumeration}, is the smallest positive root of $\mathsf{W}(x)\mathsf{B}(x)=1$, and it is smaller than the radius of convergence $\rho_{B}\approx0.19257$ of $\mathsf{B}(x)$, because $\mathsf{W}(x)\mathsf{B}(x)$ increases from $0$ to $+\infty$ when $x$ increases from $0$ to $\rho_{B}$ (\autoref{lem:labelled_singularities}, \autoref{lem:bulbs_labelled_asymptotics}, \autoref{lem:connected_with_bulbs} and \autoref{lem:graphs_without_bulbs_negligible}).
In the same way, $\rho_{u}$, denoted by $\rho_{D_{u}}$ in \autoref{sec:asymptotic_enumeration}, is the smallest positive root of $\mathsf{W}_{u}(x)\mathsf{B}_{u}(x)=1$, where $\mathsf{W}_{u}(x)$ is the ordinary generating function of unlabeled stems (\autoref{lem:unlabelled_singularities}, \autoref{lem:unlabelled_connected_with_bulbs} and \autoref{lem:unlabelled_graphs_without_bulbs_negligible}).
For unlabeled graphs, the sequences of stems and bulbs that are equal to their reverse give an additional term, whose radius of convergence is larger than $\rho_{u}$ (\autoref{lem:unlabelled_gf_equalities} and \autoref{lem:unlabelled_connected_with_bulbs}).
For the limit laws, a second variable marks the edges or the bulbs. For connected graphs, we follow the method of the meromorphic schema \cite[Theorem~IX.9]{Fl08}; for all graphs, we prove the estimate of \autoref{prop:set_of_simple_pole} uniformly in the second variable, with an estimate of Laguerre polynomials (\autoref{sec:limit_laws}).

\paragraph{Ends.}
We do not classify the extremal attachments.
By \autoref{th:structure}(iii), a non-trivial extremal attachment is determined by a bulb and a stem, so the generating functions of extremal attachments and of ends converge in the disc $|x|<\rho_{B}$ (\autoref{lem:labelled_singularities}).
Such upper bounds on the generating functions of ends and of extremal attachments are enough to determine $\rho$ and $\rho_{u}$.
The constants $a$, $b$ and $c$ of \autoref{th:labelled_asymptotics}, $a_{u}$, $b_{u}$ and $c_{u}$ of \autoref{th:unlabelled_asymptotics}, and the numbers $\kappa_{Y}$ and $\kappa_{V}$ of the limit laws, and their unlabeled versions, depend on the ends, and we do not compute them. The constants $a$ and $a_{u}$ also depend on the connected graphs without bulbs, and $a_{u}$ also depends on the unlabeled bulbs $(B,p_{1},p_{2})$ that are isomorphic to $(B,p_{2},p_{1})$.

\paragraph{Organization of the paper.}
\autoref{sec:preliminaries} contains the definitions and the minor-obstructions of the class.
\autoref{sec:structure_of_graphs} proves the decomposition of connected graphs into bulbs, stems and ends (\autoref{th:structure}), and bounds the number of connected graphs without bulbs.
\autoref{sec:structure_of_bulbs} describes the structure of bulbs.
\autoref{sec:exact_counting} gives the generating functions of the basic objects and the classification of bulbs, with their generating functions (\autoref{th:bulb_classification}).
\autoref{sec:graphs_with_bulbs} gives the generating function of the connected graphs with at least one bulb, for labeled graphs (\autoref{sec:exact_labelled}) and for unlabeled graphs (\autoref{sec:exact_unlabelled}); \autoref{lem:unlabelled_bulbs} in \autoref{sec:exact_unlabelled} gives the generating function of unlabeled bulbs.
\autoref{sec:asymptotic_enumeration} gives the closed forms of $\mathsf{B}(x)$ and $\mathsf{B}_{u}(x)$ and the numerical values of $\gamma$ and $\gamma_{u}$, and proves \autoref{th:labelled_asymptotics} and \autoref{th:unlabelled_asymptotics}. \autoref{sec:limit_laws} proves the limit laws, and also limit laws for the number of non-trivial bulbs and for the number of edges of an abstract bulb.
\autoref{sec:concluding_remarks} contains remarks on connectivity and on automorphisms, and open problems.
\autoref{sec:ladder_minors} proves \autoref{lem:pw2_ladder_minors}, \autoref{sec:closed_forms} explains how the closed forms of $\mathsf{B}(x)$ and $\mathsf{B}_{u}(x)$ were computed, and \autoref{sec:computer_checks} describes the computer checks and how the numerical values were computed.

\section{Preliminaries}\label{sec:preliminaries}

We denote by $\mathbb{N}$ the set of non-negative integers.

Given two integers $a,b\in\mathbb{N}$, we denote the set $\{m\in\mathbb{N} \mid a\leq m\leq b\}$ by $[a,b].$
If $a>b$, then $[a,b]$ is empty.
 For an integer $m\geq 0,$ we set $[m]=[1,m]$; so $[0]$ is empty.

\subsection{Basic concepts on graphs}\label{sec:basic_concepts}
A \emph{graph} is a pair $G=(V,E)$, where $V$ is a finite set and $E \subseteq {V \choose 2}$.
So all graphs in this paper are finite, undirected, and have no loops or multiple edges.
We write $V(G) = V$ and $E(G) = E$, and we write $uv$ (or $vu$) for the edge $\{u,v\}$.
For the terms on graphs that are not defined here, see~\cite{Diestel17grap}.

Given two graphs $G_{1}$ and $G_{2},$ we define the \emph{union} of $G_1$ and $G_2$ by $G_{1}\cup G_{2}=(V(G_{1})\cup V(G_{2}),E(G_{1})\cup E(G_{2})).$

Given a vertex $v \in V(G),$ we denote by $N_{G}(v)$ the set of vertices of $G$ that are adjacent to $v$ in $G.$
Also, given a set $S \subseteq V(G),$ we set $N_{G}(S) = \bigcup_{v \in S} N_{G}(v) \setminus S$.

For $S \subseteq V(G),$ the \emph{subgraph of $G$ induced by $S$} is $G[S] = (S, E(G) \cap {S \choose 2})$, and we write $G - S$ for $G[V(G) \setminus S]$.
For a set of edges $\{e_1,\dots, e_s\}\subseteq E(G)$, we write $G-\{e_1,\dots, e_s\}$ for $(V(G),E(G)\setminus\{e_1,\dots, e_s\})$.
For two vertices $x$ and $y$ of $G$, an \emph{$(x,y)$-path} of $G$ is a path of $G$ with endpoints $x$ and $y$, and two $(x,y)$-paths are \emph{internally vertex-disjoint} if $x$ and $y$ are their only common vertices.

A connected component of a graph $G$ is \emph{trivial} if it has no edge, that is, if it consists of one vertex.

\paragraph{Rooted graphs.}
Let $q$ be a non-negative integer.
A \emph{$q$-rooted graph} (or \emph{$q$-graph} for short) is a tuple ${\bf G}=(G,v_{1},\ldots,v_{q})$, where $G$ is a graph and $v_{1},\ldots,v_{q}$ is a sequence (with possible repetitions) of vertices of $G$.
We call $v_{1},\ldots,v_{q}$ the \emph{roots} of ${\bf G}$ and $G$ the \emph{graph} of ${\bf G}$.
The order of the roots matters: if $v_{1}\neq v_{2}$, then $(G,v_{1},v_{2})$ and $(G,v_{2},v_{1})$ are different $2$-graphs.
We do not distinguish between ${\bf G}$ and its graph $G$ when we refer to graph-theoretic properties of $G$.
For instance, when we say that ${\bf G}$ is connected, we mean that its graph $G$ is connected.
We also regard graphs as $0$-graphs.

\paragraph{Graph minors.}
The \emph{contraction} of an edge $e = uv \in E(G)$ gives the graph $G'$ obtained from $G - \{ u, v \}$ by adding a new vertex $w$ adjacent to all vertices in the set $(N_{G}(u) \cup N_{G}(v)) \setminus \{ u, v \}.$
Given two graphs $G$ and $G'$, we say that $G'$ is a \emph{minor} of $G$ if $G'$ can be obtained from $G$ by a (possibly empty) sequence of vertex deletions, edge deletions, and edge contractions.
Equivalently (see~\cite[Section~1.7]{Diestel17grap}), $G'$ is a minor of $G$ if there are pairwise disjoint non-empty sets $X_{u}\subseteq V(G)$, $u\in V(G')$, called \emph{branch sets}, such that each $G[X_{u}]$ is connected and, for every edge $uw$ of $G'$, some edge of $G$ has one endpoint in $X_{u}$ and the other in $X_{w}$.
The \emph{cyclomatic number} of a graph with $n$ vertices, $m$ edges and $c$ connected components is $m-n+c$.

Let ${\bf G}=(G,r_{1},\ldots,r_{q})$ and ${\bf G}'=(G',r'_{1},\ldots,r'_{q})$ be $q$-graphs.
We say that ${\bf G}'$ is a \emph{rooted minor} of ${\bf G}$ if there are branch sets $X_{u}$, $u\in V(G')$, as above, such that $r_{i}\in X_{r'_{i}}$ for every $i\in[q]$, and no branch set contains two distinct roots of ${\bf G}$.
In other words, $G'$ is obtained from $G$ without deleting roots and without contracting edges whose endpoints are both roots, and the $i$-th root of ${\bf G}$ becomes the $i$-th root of ${\bf G}'$, for every $i\in[q]$.

Rooted minors are compatible with gluing at the roots.
Let ${\bf G}_{1}=(G_{1},r_{1},\ldots,r_{q})$ and ${\bf G}_{2}=(G_{2},r_{1},\ldots,r_{q})$ be $q$-graphs with $V(G_{1})\cap V(G_{2})=\{r_{1},\ldots,r_{q}\}$.
For $j\in[2]$, let ${\bf H}_{j}=(H_{j},s_{1},\ldots,s_{q})$ be a rooted minor of ${\bf G}_{j}$, where $V(H_{1})\cap V(H_{2})=\{s_{1},\ldots,s_{q}\}$.
Then $(H_{1}\cup H_{2},s_{1},\ldots,s_{q})$ is a rooted minor of $(G_{1}\cup G_{2},r_{1},\ldots,r_{q})$: for every $i\in[q]$, take as branch set of $s_{i}$ the union of the branch sets of $s_{i}$ for ${\bf H}_{1}$ and for ${\bf H}_{2}$, and keep all other branch sets.
Also, if ${\bf G}'$ is a rooted minor of ${\bf G}$, then deleting the $i$-th root from both root sequences again gives a rooted minor.
These two facts are used in Sections~\ref{sec:structure_of_graphs} and~\ref{sec:structure_of_bulbs}, when bulbs, blocks, and attachments are combined to obtain a minor-obstruction.

\subsection{Pathwidth}
Pathwidth was defined by Robertson and Seymour~\cite{RobertsonS83grap} in terms of path decompositions.
A \emph{path decomposition} of a graph $G$ is a sequence $\langle X_{1},\ldots,X_{r}\rangle$ of subsets of $V(G)$ whose union is $V(G)$ and such that
for every edge $uv\in E(G)$, some $X_{i}$ contains both $u$ and $v$, and
for every $v\in V(G)$, if $I_{v}=\{i\mid v\in X_{i}\}$, then $I_{v}=[\min I_{v},\max I_{v}]$.
 The \emph{width} of $\langle X_{1},\ldots,X_{r}\rangle$ is $\max\{|X_{i}|-1\mid i\in[r]\}$.
 The \emph{pathwidth} of $G$, denoted by $\pw(G)$, is the minimum width of a path decomposition of $G$.

Pathwidth has several equivalent definitions (see, e.g.,~\cite{Bodlaender98}).
 One of them, which we use often in this paper, is based on layouts.

\paragraph{Graph layouts.}
A \emph{layout} of a graph $G$ is a sequence $σ=\langle v_{1},\ldots,v_{r}\rangle$ of distinct vertices of $G$.
 A layout of $G$ is \emph{partial} if it does not contain all vertices of $G$; otherwise it is \emph{complete}.
We use $V(σ)$ to denote the set of vertices of the layout $σ$.

Given two layouts $σ=\langle v_{1},\ldots,v_{r}\rangle$ and $τ=\langle u_{1},\ldots,u_{s}\rangle$, where $V(σ)\cap V(τ)=\emptyset$, we define the \emph{concatenation} of $σ$ and $τ$ by $σ\oplus τ=\langle v_{1},\ldots,v_{r},u_{1},\ldots,u_{s}\rangle$.
 For a set $S$, we denote by $σ|_{S}$ the layout obtained from $σ$ by removing all vertices that are not in $S$. For a graph $H$, we write $σ|_{H}$ for $σ|_{V(H)}$.

Let $σ=\langle v_{1},\ldots,v_{n}\rangle$ be a complete layout of a graph $G$ on $n$ vertices.
For each $i\in[n]$, we define the \emph{support} of $v_{i}$ (in $σ$) as the set of vertices in $\{v_{1},\ldots,v_{i-1}\}$ that have neighbors in $\{v_{i},\ldots,v_{n}\}$, i.e., the set $N_G(\{v_{i},\ldots,v_{n}\})$.
We define the \emph{pathwidth} of $σ$ as the maximum cardinality of the support of $v_i$, over all $i\in[n]$.
This parameter is also called the \emph{vertex separation number} of $σ$~\cite{EllisST94thev}.

\begin{proposition}[\cite{Kinnersley92thevr}]
\label{prop:pw_layouts}
For every graph $G$, $\pw(G)$ is equal to the minimum pathwidth of a complete layout of $G$.
\end{proposition}

\subsection{Pathwidth at most one}
The graphs of pathwidth at most one are described by a class of trees, the caterpillars.

A \emph{caterpillar} is a tree such that removing all its vertices of degree one gives a (possibly empty) path, called the \emph{spine} of the caterpillar.

A \emph{forest of caterpillars} is a graph whose connected components are caterpillars.

\begin{proposition}[\cite{BryantFKL87}]
\label{prop:pw1_obstructions}
A  graph $G$ has pathwidth at most one if and only if
 it does not contain as a minor any of the graphs in the set
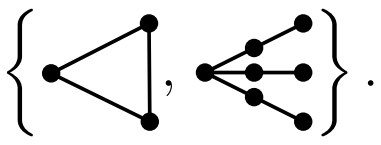
\[\left\{\dispgc{.8}{lroot1},\,\dispgc{.8}{lroot2}\right\}.\]
\end{proposition}

The next lemma is the description of the graphs of pathwidth at most one that we use in the rest of the paper.
We prove it with layouts (\autoref{prop:pw_layouts}) and with the two minor-obstructions of \autoref{prop:pw1_obstructions}.
It is easy to prove the following.

\begin{lemma}
\label{lem:pw1_caterpillars} 
A graph has pathwidth at most one if and only if it is a forest of caterpillars.
\end{lemma}

\begin{figure}[h]
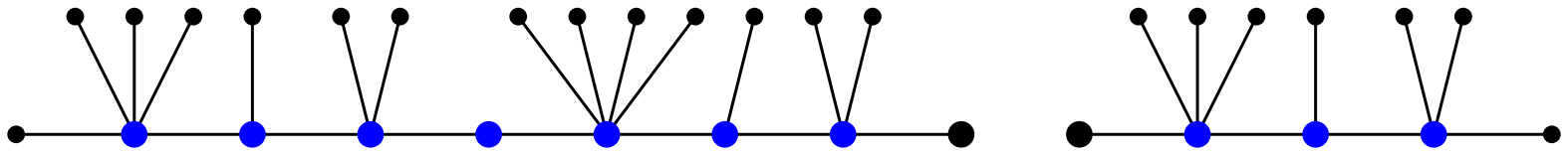

\begin{center}
\pwfigh{1cm}{forest_cat}
\end{center}
\caption{A graph of pathwidth one that is the disjoint union of two caterpillars.
 In each of them, the spine vertices are drawn in \blue{blue}.}
\label{fig:pw1_two_caterpillars}
\end{figure}

\cref{fig:pw1_two_caterpillars} shows a graph of pathwidth one with two connected components: the left one has a spine with seven vertices, and the right one has a spine with three vertices (the spine vertices are drawn in \blue{blue}).

\subsection{Pathwidth at most two}
For pathwidth at most two, Kinnersley and Langston~\cite{KinnersleyL94} proved a characterization of the same kind as \autoref{prop:pw1_obstructions}, with many more minor-obstructions.

\begin{proposition}[{\cite[Theorem~9.1]{KinnersleyL94}}]
\label{prop:pw2_obstructions}
A graph $G$ has pathwidth at most two if and only if  it does not contain as a minor any of the 110 graphs depicted in  \autoref{fig:obstructions}.
\end{proposition}
Kinnersley and Langston state this result for gate matrix layouts with three tracks; a graph has such a layout if and only if its pathwidth is at most two.

\begin{figure}
\begin{center}
\resizebox{\textwidth}{!}{
\begin{minipage}{32cm}\obpic{4-3-1}\obpic{6-4-1}\obpic{8-2-1}\obpic{8-2-2}\obpic{8-2-3}\obpic{8-2-4}\obpic{8-3-1}\obpic{9-4-1}\obpic{9-4-2}\obpic{10-3-1}\obpic{11-2-1}\obpic{11-2-2}\obpic{11-3-1}\obpic{12-3-1}\obpic{12-4-1}\obpic{13-2-1}\obpic{13-3-1}\obpic{13-3-2}\obpic{13-3-3}\obpic{13-3-4}\obpic{13-3-5}\obpic{13-3-6}\obpic{13-3-7}\obpic{13-3-8}\obpic{13-3-9}\obpic{14-2-1}\obpic{14-2-2}\obpic{14-2-3}\obpic{14-2-4}\obpic{14-2-5}\obpic{14-2-6}\obpic{14-2-7}\obpic{14-2-8}\obpic{14-3-1}\obpic{14-3-2}\obpic{14-3-3}\obpic{14-3-4}\obpic{14-3-5}\obpic{14-3-6}\obpic{14-4-1}\obpic{14-4-2}\obpic{14-4-3}\obpic{14-4-4}\obpic{15-1-1}\obpic{15-1-2}\obpic{15-1-3}\obpic{15-1-4}\obpic{15-1-5}\obpic{15-2-1}\obpic{15-2-2}\obpic{15-2-3}\obpic{15-2-4}\obpic{15-2-5}\obpic{15-2-6}\obpic{15-2-7}\obpic{15-3-1}\obpic{15-3-2}\obpic{15-3-3}\obpic{15-3-4}\obpic{15-4-1}\obpic{16-2-1}\obpic{16-2-2}\obpic{16-2-3}\obpic{16-2-4}\obpic{16-2-5}\obpic{16-2-6}\obpic{16-3-1}\obpic{16-3-2}\obpic{16-3-3}\obpic{17-1-1}\obpic{17-1-2}\obpic{17-1-3}\obpic{17-2-1}\obpic{17-2-2}\obpic{17-2-3}\obpic{17-2-4}\obpic{17-2-5}\obpic{17-2-6}\obpic{17-2-7}\obpic{18-1-1}\obpic{18-1-2}\obpic{18-1-3}\obpic{18-1-4}\obpic{18-1-5}\obpic{18-1-6}\obpic{18-1-7}\obpic{18-1-8}\obpic{18-1-9}\obpic{18-1-10}\obpic{18-2-1}\obpic{18-2-2}\obpic{18-3-1}\obpic{19-1-1}\obpic{19-1-2}\obpic{19-1-3}\obpic{19-2-1}\obpic{19-3-1}\obpic{20-1-1}\obpic{20-2-1}\obpic{21-1-1}\obpic{22-0-1}\obpic{22-0-2}\obpic{22-0-3}\obpic{22-0-4}\obpic{22-0-5}\obpic{22-0-6}\obpic{22-0-7}\obpic{22-0-8}\obpic{22-0-9}\obpic{22-0-10}
\end{minipage}}
\end{center}
\caption{The set ${\bf obs}({\cal G})$ of the minor-obstructions for graphs of pathwidth at most two.
 The first number in the code of a graph is its number of vertices, the second one is its cyclomatic number, and the third one is an index.
 The color of an obstruction shows where the paper names it for the first time: in the proof of \autoref{lem:block_two_poles} (cyan), in the proof of \autoref{lem:two_non_apex_members} (teal), in \autoref{obs:two_long_paths} and \autoref{sec:central_block} on the central block of a bulb (salmon), in the proofs of \autoref{obs:implant_lock} and \autoref{obs:implant_caterpillar} on implants (orange), in the proofs of the observations on pencils and doors in \autoref{sec:bulb_outside_central_block} (violet), and in Case~II of the classification of bulbs (mahogany). The 49 obstructions drawn in gray are not named in any proof.}
\label{fig:obstructions}
\end{figure}

We refer to the graphs in  \autoref{fig:obstructions} as the  \emph{minor-obstructions} of the class of graphs of  pathwidth at most two or, in short, the \emph{obstructions}.

\begin{figure}[th]
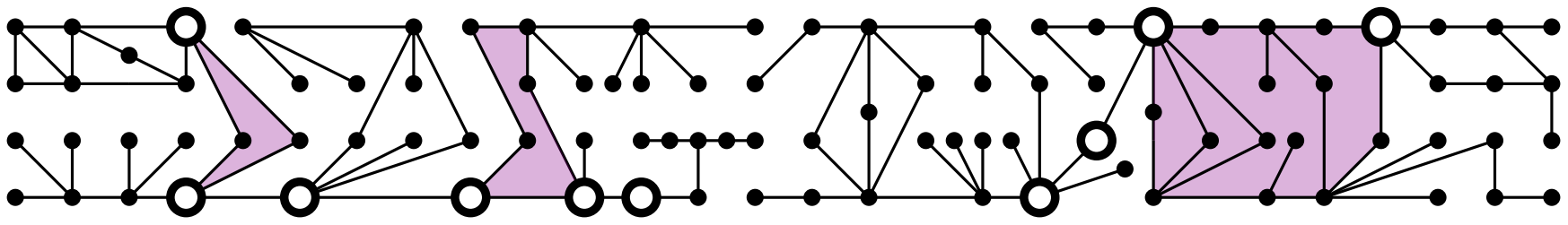

\begin{center}
\pwfigh{1.52cm}{typ_2_pw}
\end{center}
\caption{A graph $G$ of pathwidth two.
 The poles of $G$, defined in \cref{sec:stems_poles_bulbs}, are drawn as white disks.
 The blocks of the non-trivial bulbs (also defined in \cref{sec:stems_poles_bulbs}) are drawn in purple.}
\label{fig:pw2_poles_bulbs}
\end{figure}

We define
\[\Gcal=\{G\mid \pw(G)\leq 2\},\]
i.e., $\Gcal$ is the  class of graphs of pathwidth at most two, and we denote by ${\bf obs}({\cal G})$ the set of the 110 obstructions.
 We also denote by $\Ccal\subseteq  \Gcal$ the class of  all connected graphs in $\Gcal$.
\autoref{fig:pw2_poles_bulbs} shows an example of a graph in $\Gcal$.

We use the obstructions in one direction only.
To show that a configuration does not occur in a graph of $\Gcal$, we show that every graph that contains this configuration contains one of the obstructions as a minor.
Not all obstructions are needed for this: 61 of the 110 obstructions are used in \autoref{sec:structure_of_graphs}, \autoref{sec:structure_of_bulbs} and \autoref{sec:exact_counting}, and the other 49 are not used.
The converse statements are proved with path decompositions: a graph obtained by gluing bulbs, stems and ends has pathwidth at most two (\autoref{lem:gluing}), and, for every 2-graph counted as a bulb in \autoref{sec:exact_counting}, the graph obtained by adding a triangle at each pole has pathwidth at most two (\autoref{sec:bulbs_converse}).

For a graph $G$ in $\Gcal$, the analogs of the spine vertices are the \emph{poles} of $G$, defined in \cref{sec:stems_poles_bulbs}.

So far, the graphs in $\Gcal$ are defined by layouts of pathwidth at most two, by path decompositions of width at most two, or by the obstructions of
\cref{prop:pw2_obstructions}.
 Three more equivalent definitions of $\Gcal$ follow: the graphs of $\Gcal$ are the subgraphs of 2-caterpillars (\autoref{prop:pw2_caterpillars}), the minors of subdivided ladders (\autoref{lem:pw2_ladder_minors}), and the graphs whose node search number is at most three (\autoref{prop:pw2_node_search}).

\paragraph{Defining $\Gcal$ using subgraphs and minors.}

\begin{figure}[h]
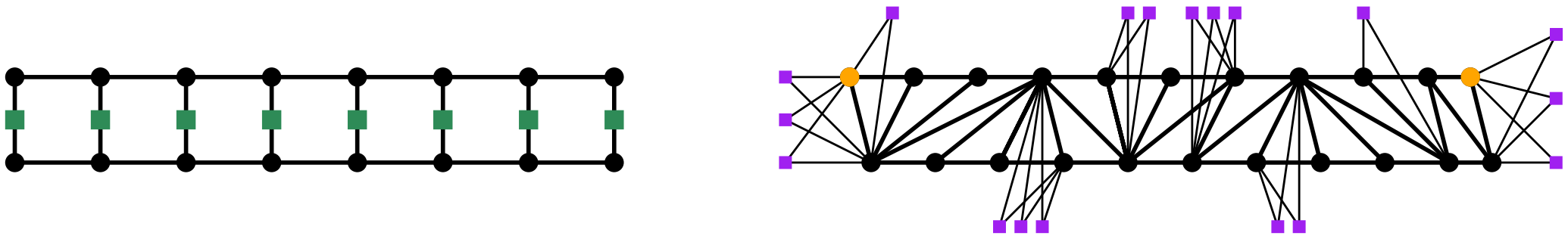

\begin{center}
\pwfigh{2cm}{stairbisa}
\end{center}
\caption{The subdivided ladder $L^{\mathsf{s}}_{8}$ on the left and a 2-caterpillar with 40 vertices on the right.
For $r\geq1$, the subdivided $r$-ladder $L^{\mathsf{s}}_{r}$ consists of two paths $a_{1}\cdots a_{r}$ and $b_{1}\cdots b_{r}$ and, for each $j\in[r]$, a vertex $s_{j}$ adjacent to $a_{j}$ and $b_{j}$ (the vertices $s_{j}$ are \mygreen{green} on the left).
The 2-caterpillar is a minor of $L^{\mathsf{s}}_{r}$ if and only if $r\geq39$ (see \autoref{sec:computer_checks}).}
\label{fig:ladder_2caterpillar}
\end{figure}

Let $r\geq 1$ be an integer.
 The  \emph{subdivided $r$-ladder}, denoted by $L^{\mathsf{s}}_{r}$, is the graph obtained from the $(2,r)$-grid (that is, the Cartesian product of $K_{2}$ and a path on $r$ vertices) by subdividing each of the $r$ edges between the two copies of the path once.
 The left part of \cref{fig:ladder_2caterpillar} shows $L^{\mathsf{s}}_{8}$, with the subdivision vertices in \mygreen{green}.
For $j\in[r]$, we denote by $a_{j}$ and $b_{j}$ the vertices of the two copies of the path in $L^{\mathsf{s}}_{r}$, so that $a_{1}\cdots a_{r}$ and $b_{1}\cdots b_{r}$ are paths, and by $s_{j}$ the vertex that subdivides the edge $a_{j}b_{j}$.

A graph $G$ is \emph{chordal} if, for every cycle $C$ of $G$ of length at least four, there are two non-consecutive vertices of $C$ that are adjacent.

A vertex $v\in V(G)$ is a \emph{simplicial} vertex of $G$ if $G[N_{G}(v)]$ is a complete graph.

A \emph{$2$-path} is a chordal graph that does not contain $K_{4}$ as a subgraph, is 2-connected, and either is isomorphic to $K_{3}$ or has exactly two simplicial vertices.

Three pairwise non-adjacent vertices of a graph $G$ form an \emph{asteroidal triple} if, for any two of them, there is a path of $G$ between these two vertices that contains no neighbor of the third one.

A \emph{2-caterpillar} is a 2-connected chordal graph that does not contain $K_{4}$ as a subgraph and has no asteroidal triple.
 (The rooted 2-caterpillars of Sections~\ref{sec:structure_of_bulbs} and~\ref{sec:exact_counting} are a different notion.)
 The right part of \cref{fig:ladder_2caterpillar} shows a 2-caterpillar; its simplicial vertices are colored \violet{violet}, and the two simplicial vertices of the $2$-path obtained by removing them are colored {\color{ipeorange}orange}.

Proskurowski~\cite{Proskurowski84Separating} defined $k$-caterpillars for every $k$.
 For $k=2$, Proskurowski and Telle give the following description of $\Gcal$.

\begin{proposition}[{\cite[Theorem~6.2 and Fact~4.7]{ProskurowskiT99}}]
\label{prop:pw2_caterpillars}
$\Gcal$ is the class of all graphs that are subgraphs of 2-caterpillars.
\end{proposition}
\emph{Remark.} Proskurowski and Telle~\cite{ProskurowskiT99} describe a 2-caterpillar as a 2-path with additional vertices, each adjacent to both endpoints of a separating edge of the 2-path. For graphs with at least three vertices, this description and the definition above give the same graphs: a 2-connected chordal graph with at least three vertices that does not contain $K_{4}$ as a subgraph is a 2-tree, and the 2-trees without asteroidal triple are these 2-paths with additional vertices. \autoref{prop:pw2_caterpillars} is not used in the rest of the paper; it relates $\Gcal$ to the 2-caterpillars of \autoref{fig:ladder_2caterpillar}.

The next lemma defines $\Gcal$ by the minor relation: the graphs of $\Gcal$ are the minors of the subdivided ladders.
We prove it directly, with path decompositions, in \autoref{sec:ladder_minors}.

\begin{lemma}
\label{lem:pw2_ladder_minors}
Let $G$ be a graph.
 Then $G\in \Gcal$ if and only if $G$ is a minor of $L^{\mathsf{s}}_{r}$ for some integer $r\geq 1$.
\end{lemma}

\paragraph{Defining $\Gcal$ using graph searching.}
In a graph searching game, a group of searchers moves on a graph to capture a fugitive.
Such games were first defined by Parsons~\cite{Parsons78-Pu,Parsons78-Th} and, independently, by Petrov~\cite{Petrov82-pr}.
The variants studied since then differ in the moves of the searchers, in what the searchers know about the position of the fugitive, and in the moves of the fugitive.
Several of these variants characterize graph parameters, such as pathwidth and treewidth; see the surveys~\cite{Bienstock91,Alspach04,FominT08anan}.
We describe the \emph{node search game}, which was defined by Kirousis and Papadimitriou~\cite{KirousisP86-Se}.

Let $G$ be a graph.
In the node search game on $G$, the searchers occupy vertices of $G$, and the fugitive resides in the edges of $G$.
A \emph{search strategy} is a finite sequence of moves; in each move, a searcher is placed on a vertex or a searcher is removed from a vertex.
The fugitive is \emph{invisible}, that is, the searchers do not know its position.
At any moment, the fugitive can move, with infinite speed, from the edge $e_{1}$ where it resides to an edge $e_{2}$ if some path of $G$ starts with $e_{1}$, ends with $e_{2}$, and has no internal vertex occupied by a searcher.
The fugitive is captured when searchers occupy both endpoints of the edge where it resides.
As the fugitive is invisible, the searchers consider the set of the edges where the fugitive may reside; these edges are called \emph{contaminated}, and the other edges are called \emph{clear}.
At the beginning, all edges are contaminated.
An edge becomes clear when both of its endpoints are occupied.
A clear edge $e$ becomes contaminated again, or is \emph{recontaminated}, if some path of $G$ starts with a contaminated edge, ends with $e$, and has no internal vertex occupied by a searcher.
A search strategy \emph{captures the fugitive} if all edges are clear at its end.
The \emph{node search number} of $G$, denoted by $\mathsf{ns}(G)$, is the minimum integer $k$ such that some search strategy captures the fugitive and, at each moment, at most $k$ vertices are occupied.
A search strategy is \emph{monotone} if no edge is recontaminated, that is, if the fugitive can never again enter a part of $G$ from which it has been expelled.

Kirousis and Papadimitriou~\cite{KirousisP86-Se} proved that the node search game is equivalent to its monotone variant: for every graph $G$, some monotone search strategy captures the fugitive with at most $\mathsf{ns}(G)$ occupied vertices at each moment.
This result, together with the results in~\cite{Moring90-Gr,Kinnersley92thevr,KirousisP85inte}, implies the following.

\begin{proposition}[\cite{KirousisP85inte,KirousisP86-Se,Moring90-Gr,Kinnersley92thevr}]
\label{prop:pw2_node_search}
For every graph $G$ with at least one edge, $\mathsf{ns}(G)=\pw(G)+1$.
In particular, $\Gcal$ consists of the graphs $G$ with $\mathsf{ns}(G)\leq 3$, that is, of the graphs for which some search strategy of three searchers captures the fugitive.
\end{proposition}

Other search games give other parameters; see~\cite{FominT08anan} for their rules.
In the \emph{edge search game}, defined by Parsons~\cite{Parsons78-Pu}, a searcher can also be moved along an edge, and an edge can be cleared only in this way.
For the edge search number $\mathsf{es}(G)$, Kirousis and Papadimitriou~\cite{KirousisP86-Se} proved that $\mathsf{ns}(G)-1\leq\mathsf{es}(G)\leq\mathsf{ns}(G)+1$.
Megiddo, Hakimi, Garey, Johnson, and Papadimitriou~\cite{MegiddoHGJP88-Th} proved that computing $\mathsf{es}(G)$ is NP-hard, and that $\mathsf{es}(G)$ can be computed in linear time when $G$ is a tree.
LaPaugh~\cite{LaPaugh93-Re} proved that the edge search game is equivalent to its monotone variant.
In the \emph{mixed search game}, defined by Bienstock and Seymour~\cite{BienstockS91mono}, the searchers can make the moves of both games, and an edge can be cleared in each of the two ways. Bienstock and Seymour proved that the mixed search game is equivalent to its monotone variant, and this gives a shorter proof of the result of LaPaugh. Takahashi, Ueno, and Kajitani~\cite{Takahashi95-Mi} proved that the mixed search number is equal to the proper pathwidth, a variant of pathwidth.
In other games, the fugitive resides in the vertices of the graph.
If the fugitive is visible~\cite{SeymourT93-Gra}, or if it is invisible and moves only when a searcher is about to be placed on the vertex where it resides~\cite{DendrisKT97fugi}, then the corresponding search number is equal to the treewidth plus one.

\section{Decomposition of graphs of pathwidth at most two}\label{sec:structure_of_graphs}

\subsection{Stems, poles, and bulbs}
\label{sec:stems_poles_bulbs}

In this subsection we define the (rooted) graphs that we use to decompose the graphs in $\Gcal$.

\paragraph{Blocks.}
An edge $e$ of a graph $G$ is a \emph{bridge} if $G-e$ has more connected components than $G$; we also call \emph{bridge} the subgraph of $G$ that consists of $e$ and its two endpoints.

A \emph{block} of a graph $G$ is either a bridge of $G$ or  a maximal 2-connected subgraph of $G$.

Given a graph $G$ and a vertex $v$ of  $G$, let $\widetilde\Ccal_{G}(v)$ be the set of the connected components of $G-v$ that contain a neighbor of $v$ (if $G$ is connected, these are all connected components of $G-v$).
 If   $\widetilde\Ccal_{G}(v)=\{\widetilde{C}_{1},\ldots,\widetilde{C}_{r}\}$, we define  $\Ccal_{G}(v)=\{G[\{v\}\cup V(\widetilde{C}_{i})] \colon  i=1,\dots,r\}$.

Given a vertex $v$ of a block $\overline{B}$ of $G$, we denote by ${F}_{G}(\overline{B},v)$ the union of all  members of $\Ccal_{G}(v)$ that contain exactly one vertex from $\overline{B}$.
 If no such member of $\Ccal_{G}(v)$ exists, then ${F}_{G}(\overline{B},v)$ is the graph with the single vertex $v$. 
For a vertex $x$ of a block $\overline{B}$ of $G$, an \emph{$x$-flap} of $\overline{B}$ is a 1-graph $(Z,x)$ where $Z$ is a member of $\Ccal_{G}(x)$ that meets $\overline{B}$ only in $x$. A \emph{flap} of $\overline{B}$ is an $x$-flap of $\overline{B}$ for some $x\in V(\overline{B})$.
So ${F}_{G}(\overline{B},x)$ is the union of the graphs of the $x$-flaps of $\overline{B}$, or the graph with the single vertex $x$ if $\overline{B}$ has no $x$-flap.
If $x,y$ are two distinct vertices of $\overline{B},$
we define the \emph{$(x,y)$-extension} 
of $\overline{B}$ as the 2-graph \[\exten(\overline{B},x,y)\coloneqq(\overline{B}\cup\cupall\{{F}_{G}(\overline{B},v)\mid v\in V(\overline{B})\setminus\{x,y\}\},x,y).\]

\paragraph{Stems.}
An \emph{abstract apex caterpillar} is a connected 1-graph $(H,v)$ such that $H-v$ is a caterpillar, and an
  \emph{abstract stem} is a connected 1-graph $(H,v)$ such that $H-v$ is a forest of caterpillars. 
By \autoref{lem:pw1_caterpillars} and \autoref{prop:pw1_obstructions}, abstract stems are exactly the connected 1-graphs that contain none of the graphs in the set
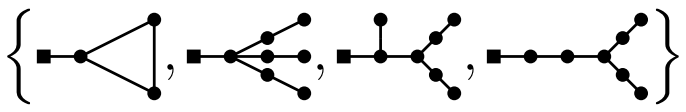
\[\left\{\dispgc{.6}{zroot1},\dispgc{.6}{zroot2},\dispgc{.6}{zroot3},\dispgc{.6}{zroot4}\right\}\]
as a rooted minor (the roots are the black squares).
Indeed, let $(H,v)$ be a connected 1-graph. If a connected component $K$ of $H-v$ is not a caterpillar, then $K$ contains one of the two graphs of \autoref{prop:pw1_obstructions} as a minor. As $K$ is connected, we can add the other vertices of $K$ to the branch sets of this minor. Then $v$ has a neighbor in one of the branch sets, and, up to symmetry, there are four possibilities for this branch set, one for each graph of the set above. Conversely, if $(H,v)$ contains one of the four graphs as a rooted minor, then $H-v$ contains one of the two graphs of \autoref{prop:pw1_obstructions} as a minor, so $H-v$ is not a forest of caterpillars.

Let $G$ be a graph and let $v$ be a vertex of $G$.
 If $H$ is a member of $\Ccal_{G}(v)$ such that the 1-graph $(H,v)$
is an abstract apex caterpillar, then we say that $(H,v)$ is \emph{a $v$-apex caterpillar of} $G$. \emph{An apex caterpillar of $G$} is a $v$-apex caterpillar of $G$ for some $v\in V(G)$.

\medskip

The \emph{$v$-stem of $G$} is the 1-graph $(H,v)$, where $H$ is the union of the graphs of all $v$-apex caterpillars of $G$, or the graph with the single vertex $v$ if $G$ has no $v$-apex caterpillar; in the second case, the $v$-stem is \emph{trivial}.
 \emph{A stem} of $G$ is a $v$-stem of $G$ for some $v\in V(G)$.
We define ${\dot{\Scal}}$ as the set of all abstract stems.

If $(T,v)$ is the $v$-stem of $G$, then every connected component of $T-v$ is a caterpillar, so $(T,v)$ is an abstract stem.

\paragraph{Bulbs.}
Let $G$ be a graph and let $\overline{B}$ be a block of $G$.

A vertex $p$ of $\overline{B}$ is an \emph{extreme} of $\overline{B}$ if the 1-graph $({F}_{G}(\overline{B},p),p)$  contains as a rooted minor one of the graphs in the set 
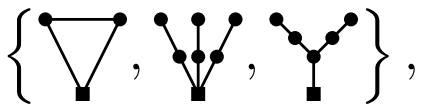
\[\left\{\dispgc{.6}{rroot1},\dispgc{.6}{rroot2},\dispgc{.6}{rroot3}\right\},\] where the black square is the root.
  We call a block $\overline{B}$ \emph{internal} if it has exactly two  extremes.

\begin{observation}
\label{obs:non_apex_member}
Let $(T,r)$ be a connected 1-graph such that $T$ is not a caterpillar. Then $(T,r)$ contains one of the graphs in the set
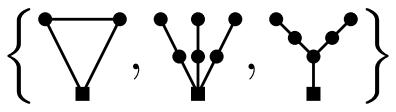
\[\left\{\dispgc{.6}{rroot1},\dispgc{.6}{rroot2},\dispgc{.6}{rroot3}\right\}\]
as a rooted minor. In particular, if $x$ is a vertex of a block $\overline{B}$ of a graph $G$ and ${F}_{G}(\overline{B},x)$ is not a caterpillar, for instance if an $x$-flap of $\overline{B}$ is not an apex caterpillar, then $x$ is an extreme of $\overline{B}$.
\end{observation}

\begin{proof}
If $T$ contains a cycle, contracting a shortest path from $r$ to this cycle gives the first graph of the set.
Otherwise, $T$ is a tree that is not a caterpillar, so its vertices of degree at least two induce a tree that is not a path. Hence some vertex $c$ has three neighbors $a_{1}$, $a_{2}$, $a_{3}$ of degree at least two. For $i\in[3]$, let $b_{i}\neq c$ be a neighbor of $a_{i}$.
If $r=c$, the branch sets $\{c\}$, $\{a_{i}\}$, $\{b_{i}\}$, $i\in[3]$, give the second graph of the set.
Otherwise, the path $P$ of $T$ from $r$ to $c$ contains at most one of $a_{1}$, $a_{2}$, $a_{3}$; we may assume that $P$ contains neither $a_{2}$ nor $a_{3}$. Then the branch sets $V(P)\setminus\{c\}$, $\{c\}$, $\{a_{2}\}$, $\{b_{2}\}$, $\{a_{3}\}$, $\{b_{3}\}$ give the third graph of the set, with the root in $V(P)\setminus\{c\}$.
\end{proof}

Let $\overline{B}$ be an internal block with  extremes $p_{1}$ and $p_{2}$.
 We say that $\overline{B}$ is \emph{weak}
if, for some $i\in\{1,2\}$, the unique graph in $\Ccal_{G}(p_{i})$ that contains $p_{3-i}$, rooted at $p_i$, is an apex caterpillar of $G$.
 By \autoref{lem:weak_block_bridge} below, every weak internal block of $G$ is a bridge.

A 2-graph ${\bf B}=(B,p_{1},p_{2})$ is a \emph{bulb of $G$} if $G$ has a block $\overline{B}$ such that
\begin{itemize}[itemsep=0.15ex]
\item[(B1)] $\overline{B}$ is an internal block of $G$ with two extremes $p_{1}$ and $p_{2}$,
\item[(B2)] $\overline{B}$ is not weak, and
\item[(B3)] $\mathbf{B}$ is the $(p_1,p_2)$-extension of  $\overline{B}$.

\end{itemize}
We do not distinguish the bulbs $(B,p_{1},p_{2})$ and $(B,p_{2},p_{1})$ of $G$: a bulb of $G$ is determined by its block, and the number of bulbs of $G$ is the number of blocks of $G$ that satisfy (B1) and (B2).

We call such a block $\overline{B}$ the \emph{block} of the bulb ${\bf B}$.

 The \emph{poles} of ${\bf B}$ are the extremes of $\overline{B}$.

A vertex $p$ of $G$ is a \emph{pole} of $G$ if it is a pole of some bulb of $G$.
Two distinct bulbs have at most one common pole.
 A bulb is \emph{trivial} if its block is a bridge (in this case, the graph of the bulb is this bridge).

\begin{figure}[h]
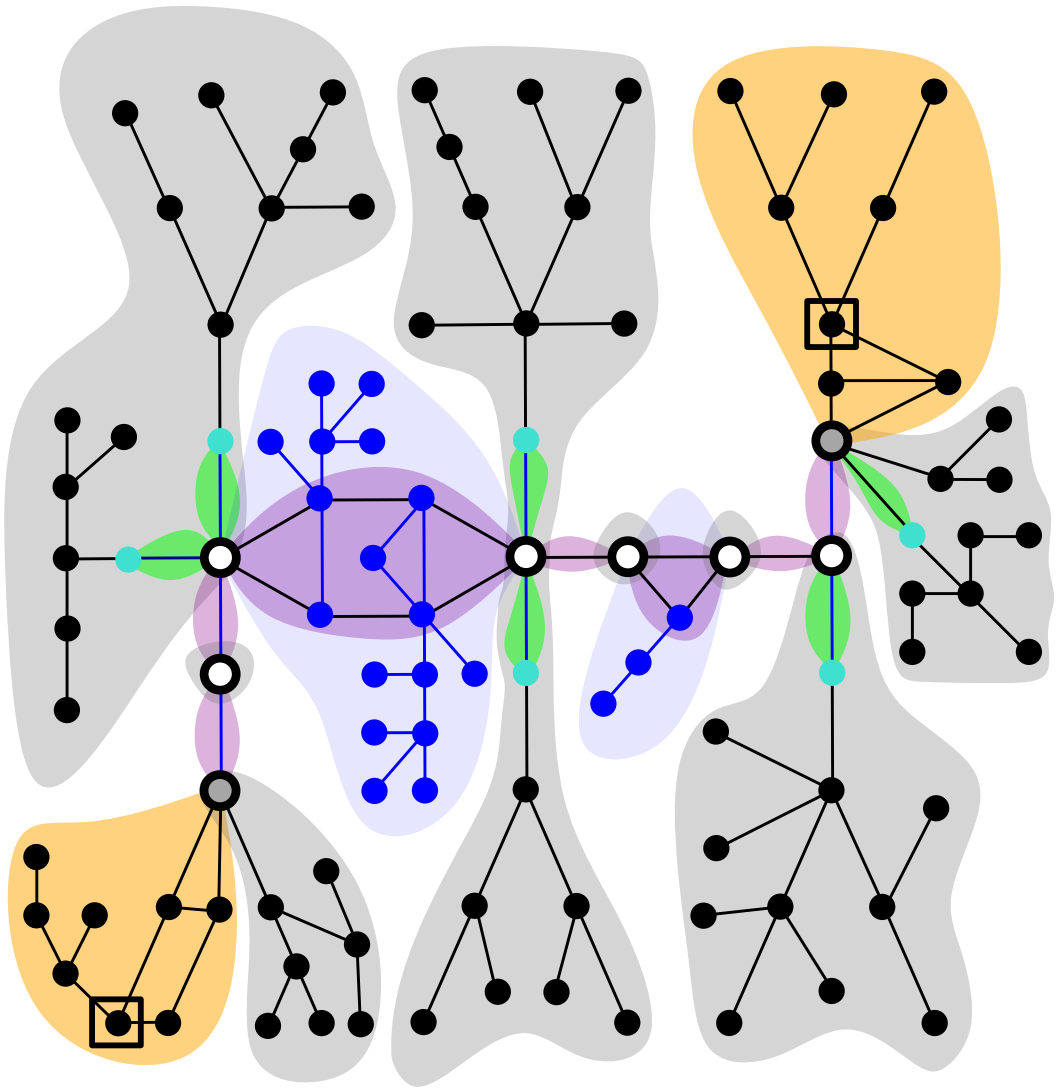

\begin{center}
\rotatebox{90}{\pwfigh{7cm}{ex1bolb3}}
\end{center}
\caption{A graph $G$ of pathwidth two.
 The internal blocks of $G$ are depicted in \purple{purple} and \green{green}.
 Among them, the green ones are weak (their vertices that are not poles are depicted in \textcolor{ipeturquoise}{turquoise}), while the purple ones are the blocks of the seven bulbs of $G$.
Among these bulbs, only two are non-trivial and are depicted in \blue{light blue}.
The eight stems of $G$ rooted at the poles of $G$ (white disks; the two extremal poles are gray disks) are shaded in gray.
 Three of them are trivial.
The two extremal attachments (defined in \autoref{sec:decomposing_graphs}) rooted at the extremal poles are depicted in \darkorange{orange}; the vertices in the black squares are factorization vertices of these attachments (see \autoref{lem:factorization_point}).}
\label{fig:blocks_bulbs_stems}
\end{figure}

Not every internal block is the block of a bulb (see \autoref{fig:blocks_bulbs_stems}).

The next lemma shows that a block of a graph of $\Gcal$ has at most two extremes; so a block with at least two extremes is internal.
In the proof, three extremes give one of ten obstructions as a minor.

\begin{lemma}
\label{lem:block_two_poles}
If $G\in\Gcal$ and $\overline{B}$ is a block of $G$, then $\overline{B}$ has at most two extremes.

\end{lemma}

\begin{proof}
Suppose that $\overline{B}$ has three extremes $x$, $y$, and $z$. Then $\overline{B}$ is not a bridge, so it is 2-connected.
We first show that the 3-graph $(\overline{B},x,y,z)$ has as a rooted minor a triangle whose three vertices are the roots.
Let $Q$ be a cycle of $\overline{B}$ that contains $x$ and $y$; such a cycle exists because $\overline{B}$ is 2-connected.
If $z\in V(Q)$, we take as branch sets the three subpaths of $Q$ that start at $x$, $y$, and $z$, respectively, and end just before the next of these three vertices on $Q$.
Otherwise, as $\overline{B}$ is 2-connected, there are two paths from $z$ to two distinct vertices $c_{1}$ and $c_{2}$ of $Q$ that have only $z$ in common and have no internal vertex in $Q$; let $P$ be their union.
The vertices $c_{1}$ and $c_{2}$ split $Q$ into two paths $Q_{1}$ and $Q_{2}$ with endpoints $c_{1}$ and $c_{2}$.
If $x$ and $y$ belong to the same path $Q_{j}$, then $x$, $y$, and $z$ belong to the cycle $Q_{j}\cup P$, and we conclude as before.
Otherwise, we may assume that $x$ is an internal vertex of $Q_{1}$ and $y$ is an internal vertex of $Q_{2}$, and we take the branch sets $V(Q_{1})\setminus\{c_{2}\}$, $V(Q_{2})\setminus\{c_{1}\}$, and $V(P)\setminus\{c_{1},c_{2}\}$.

As $x$, $y$, and $z$ are extremes of $\overline{B}$, for each $v\in\{x,y,z\}$ the 1-graph $(F_{G}(\overline{B},v),v)$ contains one of the graphs in
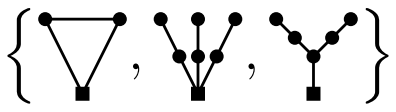
\[\left\{\dispgc{.6}{rroot1},\dispgc{.6}{rroot2},\dispgc{.6}{rroot3}\right\}\]
as a rooted minor.
The graphs $\overline{B}$, $F_{G}(\overline{B},x)$, $F_{G}(\overline{B},y)$, and $F_{G}(\overline{B},z)$ pairwise meet only in vertices of $\{x,y,z\}$.
By the compatibility of rooted minors with gluing at the roots (\autoref{sec:basic_concepts}), $G$ contains as a minor a graph obtained from a triangle by identifying each of its three vertices with the root of one of these three 1-graphs.
There are ten such graphs, one for each multiset of three of these 1-graphs, and they are the obstructions
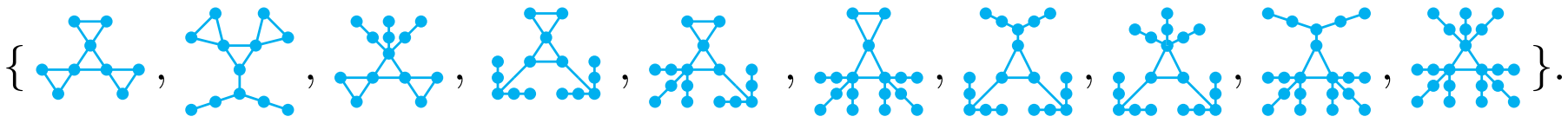
\[\{\obspwpw{9-4-1},\obspwpw{12-3-1},\obspwpw{13-3-1},\obspwpw{15-2-1},\obspwpw{16-2-1},\obspwpw{17-2-1},\obspwpw{18-1-7},\obspwpw{19-1-1},\obspwpw{20-1-1},\obspwpw{21-1-1}\}.\]
This is a contradiction.
 
\end{proof}
The next lemma shows that only bridges can be weak internal blocks.
So condition (B2) in the definition of bulbs excludes only internal blocks that are bridges.

\begin{lemma}
\label{lem:weak_block_bridge}
Every weak internal block of a graph $G$ is a bridge.
\end{lemma}

\begin{proof}
Let $\overline{B}$ be an internal block of $G$ that is not a bridge, and let $p_{1}$ and $p_{2}$ be its extremes.
Let $i\in[2]$, and let $S$ be the member of $\Ccal_{G}(p_{i})$ that contains $p_{3-i}$.
As $\overline{B}$ is 2-connected, $S-p_{i}$ contains $\overline{B}-p_{i}$, hence a neighbor $w\neq p_{i}$ of $p_{3-i}$ in $\overline{B}$.
The graph $S-p_{i}$ also contains $F=F_{G}(\overline{B},p_{3-i})$, and $w\notin V(F)$.
As $p_{3-i}$ is an extreme of $\overline{B}$, the 1-graph $(F,p_{3-i})$ contains one of the graphs in
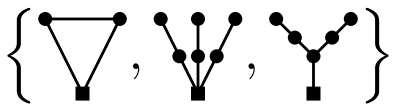
\[\left\{\dispgc{.6}{rroot1},\dispgc{.6}{rroot2},\dispgc{.6}{rroot3}\right\}\]
as a rooted minor.
So the subgraph of $S-p_{i}$ obtained from $F$ by adding the vertex $w$ and the edge $p_{3-i}w$ contains as a minor a graph obtained from one of these three graphs by adding a new vertex adjacent to the root.
Each of these three new graphs contains one of the graphs of \autoref{prop:pw1_obstructions} as a subgraph.
Hence $S-p_{i}$ does not have pathwidth at most one, so it is not a caterpillar (\autoref{lem:pw1_caterpillars}), and $(S,p_{i})$ is not an apex caterpillar.
As this holds for every $i\in[2]$, $\overline{B}$ is not weak.
\end{proof}

Let $v$ be a vertex of a graph $G\in\Gcal$. The next lemma shows that all members of $\Ccal_{G}(v)$, except at most two, are apex caterpillars when they are rooted at $v$.
This lemma implies \autoref{cor:pole_two_bulbs}: a pole of $G$ is a pole of at most two bulbs of $G$.

\begin{lemma}
\label{lem:two_non_apex_members}
Let $G\in\Gcal$ and let $v\in V(G)$. Then at most two members $H$ of $\Ccal_{G}(v)$ are such that $(H,v)$ is not an apex caterpillar.
\end{lemma}

\begin{proof}
Let $H$ be a member of $\Ccal_{G}(v)$ such that $(H,v)$ is not an apex caterpillar. As $H-v$ is connected, $(H,v)$ is not an abstract stem, so it contains one of the graphs in
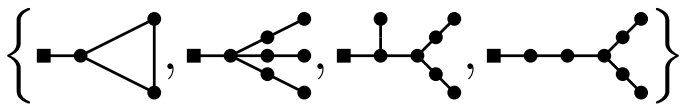
\[\left\{\dispgc{.6}{zroot1},\dispgc{.6}{zroot2},\dispgc{.6}{zroot3},\dispgc{.6}{zroot4}\right\}\]
as a rooted minor.
If three members of $\Ccal_{G}(v)$ had this property, then, by the compatibility of rooted minors with gluing at the roots (\autoref{sec:basic_concepts}), $G$ would contain as a minor a graph obtained by identifying the roots of three of these four 1-graphs (repetitions allowed). There are twenty such graphs, and they are the obstructions
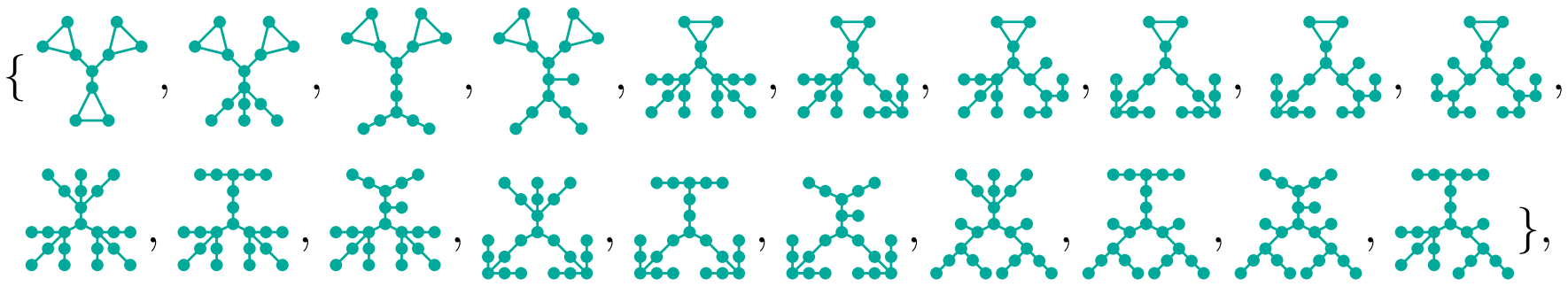
\begin{gather*}
\{\obspwpw{10-3-1},\obspwpw{14-2-1},\obspwpw{14-2-2},\obspwpw{14-2-3},\obspwpw{18-1-1},\obspwpw{18-1-2},\obspwpw{18-1-3},\obspwpw{18-1-4},\obspwpw{18-1-5},\obspwpw{18-1-6},\\
\obspwpw{22-0-1},\obspwpw{22-0-2},\obspwpw{22-0-3},\obspwpw{22-0-4},\obspwpw{22-0-5},\obspwpw{22-0-6},\obspwpw{22-0-7},\obspwpw{22-0-8},\obspwpw{22-0-9},\obspwpw{22-0-10}\},
\end{gather*}
a contradiction.
\end{proof}

\begin{corollary}
\label{cor:pole_two_bulbs}
If $G\in\Gcal$ and $p$ is a pole of $G$, then $p$ is a pole of at most two bulbs of $G$.
\end{corollary}

\begin{proof}
Suppose that $p$ is a pole of three bulbs. Their blocks are distinct and contain $p$, so they belong to three distinct members of $\Ccal_{G}(p)$. As these blocks are not weak, none of these members, rooted at $p$, is an apex caterpillar, a contradiction to \autoref{lem:two_non_apex_members}.
\end{proof}

The next lemma shows that a member $M$ of $\Ccal_{G}(x)$ that contains the block of a bulb is not an apex caterpillar when it is rooted at $x$.
Together with \autoref{lem:two_non_apex_members}, this lemma is used in \autoref{sec:decomposing_graphs} to show that the bulbs of a connected graph of $\Gcal$ form a sequence.

\begin{lemma}
\label{lem:member_with_bulb}
Let $G$ be a graph, let $x\in V(G)$, and let $M$ be a member of $\Ccal_{G}(x)$ that contains the block of a bulb of $G$. Then $(M,x)$ is not an apex caterpillar.
\end{lemma}

\begin{proof}
Let $Y$ be the block of a bulb of $G$ that is contained in $M$, and let $y_{1}$ and $y_{2}$ be its poles.
If $x\notin V(Y)$ and $Y$ is not a bridge, then $M-x$ contains $Y$, hence a cycle, and so it contains $K_{3}$ as a minor.
If $x\notin V(Y)$ and $Y$ is a bridge, we may assume that $x$ and $y_{1}$ are in the same connected component of the graph obtained from $G$ by removing the edge $y_{1}y_{2}$.
Let $S$ be the member of $\Ccal_{G}(y_{1})$ that contains $y_{2}$.
As $Y$ is not weak, $S-y_{1}$ is not a caterpillar; as $S-y_{1}$ is connected, it does not have pathwidth at most one (\autoref{lem:pw1_caterpillars}), so it contains one of the graphs of \autoref{prop:pw1_obstructions} as a minor.
Every path from $y_{2}$ to $x$ contains $y_{1}$, so $S-y_{1}$ is a connected subgraph of $G-x$ that contains $y_{2}$; hence $S-y_{1}$ is a subgraph of $M-x$.
If $x$ is a pole of $Y$, say $x=y_{1}$, then $M$ is the member of $\Ccal_{G}(y_{1})$ that contains $y_{2}$, and we conclude in the same way, as $Y$ is not weak.
If $x\in V(Y)$ is not a pole of $Y$, then $Y$ is not a bridge, and $M-x$ contains $F_{G}(Y,y_{1})$ and a neighbor $w\neq x$ of $y_{1}$ in $Y$, where $w\notin V(F_{G}(Y,y_{1}))$. As $y_{1}$ is an extreme of $Y$, we conclude as in the proof of \autoref{lem:weak_block_bridge}.
In all cases, $M-x$ does not have pathwidth at most one, so it is not a caterpillar (\autoref{lem:pw1_caterpillars}), and $(M,x)$ is not an apex caterpillar.
\end{proof}

\subsection{Decomposing graphs of pathwidth at most two}\label{sec:decomposing_graphs}

\paragraph{The class $\Dcal$.}
Recall that $\Ccal$ is the class of all connected graphs in $\Gcal$.
Given $k\geq 0$, we define $\Ccal^{(k)}$ to be the class of graphs in $\Ccal$
with $k$ bulbs.
 We also set \[\Dcal=\bigcup_{k\geq 1}\Ccal^{(k)}.\]

The next lemma shows that the bulbs of a graph in $\Dcal$ form a sequence, in which two consecutive bulbs have a common pole.
The proof considers the block--cut-vertex tree of the graph and uses \autoref{lem:member_with_bulb} to show that the blocks of the bulbs form a path in this tree.

\begin{lemma}
\label{lem:bulbs_sequence}
Let $G\in\Dcal$. There are an ordering $\Bcal=\langle {\bf B}_{1},\ldots,{\bf B}_{r}\rangle$ of the bulbs of $G$ and an ordering ${\cal P}=\langle p_{1},\ldots,p_{r+1}\rangle$ of the poles of $G$ such that
\begin{itemize}
\item for $i\in[r]$, $p_{i}$ and $p_{i+1}$ are the poles of ${\bf B}_{i}$, and
\item for $i\in[r-1]$, ${\bf B}_{i}$ and ${\bf B}_{i+1}$ are the only bulbs of $G$ that have $p_{i+1}$ as a pole.
\end{itemize}
These two orderings are unique, up to reversal.
\end{lemma}

\begin{proof}
Every pole $p$ of a bulb with block $\overline{B}$ is a cut vertex of $G$, because $F_{G}(\overline{B},p)$ has more than one vertex.
If $p$ is a pole of a bulb with block $X$, and $p$ belongs to the block $Y\neq X$ of another bulb, then the member of $\Ccal_{G}(p)$ that contains $X$ meets $Y$ only in $p$, so it is a $p$-flap of $Y$ that is not an apex caterpillar (\autoref{lem:member_with_bulb}). By \autoref{obs:non_apex_member}, $p$ is an extreme of $Y$, that is, a pole of the bulb whose block is $Y$.
As $G$ is connected, we can consider the block--cut-vertex tree of $G$ (see \cite[Section~3.1]{Diestel17grap}): its vertices are the blocks and the cut vertices of $G$, and a block is adjacent to the cut vertices that it contains.
The blocks of the bulbs and the poles of $G$ induce a subforest $\Phi$ of this tree.
In $\Phi$, every block has degree two, and, by \autoref{cor:pole_two_bulbs}, every pole has degree at most two. Hence every connected component of $\Phi$ is a path whose endpoints are poles.

Suppose that $\Phi$ is not connected, and let $X_{0},x_{1},X_{1},\ldots,x_{t},X_{t}$, with $t\geq 1$, be a shortest path of the block--cut-vertex tree between two blocks of bulbs $X_{0}$ and $X_{t}$ that belong to different components of $\Phi$.
The member of $\Ccal_{G}(x_{1})$ that contains $X_{t}-x_{1}$ meets $X_{0}$ only in $x_{1}$, and it is not an apex caterpillar (\autoref{lem:member_with_bulb}), so, by \autoref{obs:non_apex_member}, $x_{1}$ is an extreme of $X_{0}$, that is, a pole of the bulb whose block is $X_{0}$.
If $t=1$, then in the same way $x_{1}$ is a pole of the bulb whose block is $X_{1}$, so $X_{0}$ and $X_{1}$ belong to the same component of $\Phi$, a contradiction.
If $t\geq 2$, then in the same way $x_{1}$ and $x_{2}$ are extremes of $X_{1}$, so $X_{1}$ is an internal block (\autoref{lem:block_two_poles}).
The member of $\Ccal_{G}(x_{1})$ that contains $x_{2}$ contains $X_{t}$, and the member of $\Ccal_{G}(x_{2})$ that contains $x_{1}$ contains $X_{0}$; by \autoref{lem:member_with_bulb}, neither of them, rooted at $x_{1}$ and at $x_{2}$ respectively, is an apex caterpillar, so $X_{1}$ is not weak.
Hence $X_{1}$ is the block of a bulb, and one of the paths $X_{0},x_{1},X_{1}$ and $X_{1},x_{2},\ldots,x_{t},X_{t}$ is a shorter path between blocks of bulbs that belong to different components of $\Phi$, a contradiction.

Therefore $\Phi$ is a path. Following it from one endpoint, we meet $p_{1}$, the block of ${\bf B}_{1}$, $p_{2}$, \ldots, the block of ${\bf B}_{r}$, $p_{r+1}$, and this gives orderings $\Bcal$ and ${\cal P}$ as in the statement.
Conversely, for any orderings as in the statement, this sequence is a path of $\Phi$ through all its vertices, so the two orderings are unique, up to reversal.
\end{proof}

For $G$, $\Bcal$, and ${\cal P}$ as in \autoref{lem:bulbs_sequence}, we call $p_{1}$ and $p_{r+1}$ the \emph{extremal poles} of $G$ and  $p_{2},\ldots,p_{r}$ \emph{internal poles} of $G$.
 The graph $G$ always has exactly two extremal poles, and it may have no internal pole.

Let $G\in \Dcal$ and let $p$ be a pole of $G$.
A \emph{$p$-attachment} of $G$ is a 1-graph $(H,p)$ where $H$ is a member of $\Ccal_{G}(p)$ that contains no pole of $G$ other than $p$.
If there is no such member, the \emph{$p$-attachment} of $G$ is the 1-graph whose graph has the single vertex $p$; we call it \emph{trivial}.

An \emph{attachment} of $G$ is a $p$-attachment of $G$ for some pole $p$.
The vertex sets of two attachments are either disjoint or meet only in a common pole. Indeed, two distinct members of $\Ccal_{G}(p)$ meet only in $p$. If $(H,p)$ and $(H',p')$ are attachments with $p\neq p'$, then $p'\notin V(H)$, as $H$ contains no pole of $G$ other than $p$; so, if $H$ met $H'$, the connected graph $H$ would be contained in the connected component $H'-p'$ of $G-p'$, and $H'$ would contain the pole $p\neq p'$, a contradiction.

Similarly, the vertex sets of a bulb and an attachment are either disjoint or meet only in a common pole. Let ${\bf B}=(B,q_{1},q_{2})$ be a bulb of $G$ with block $\overline{B}$. The only poles of $G$ in $V(B)$ are $q_{1}$ and $q_{2}$. First, a pole of $G$ that belongs to $\overline{B}$ is a pole of ${\bf B}$ (see the proof of \autoref{lem:bulbs_sequence}). Second, if a pole $p$ of $G$ belongs to ${F}_{G}(\overline{B},z)$, with $z\in V(\overline{B})\setminus\{q_{1},q_{2}\}$ and $p\neq z$, then the member of $\Ccal_{G}(z)$ that contains $p$ contains the block of a bulb with pole $p$, so it is a $z$-flap of $\overline{B}$ that is not an apex caterpillar (\autoref{lem:member_with_bulb}), and $z$ is an extreme of $\overline{B}$ (\autoref{obs:non_apex_member}), a contradiction. Now let $(H,p)$ be an attachment of $G$. If $p\notin\{q_{1},q_{2}\}$, then $p\notin V(B)$, so the connected graph $B$ lies in one connected component of $G-p$; this component is not $H-p$, because $B$ contains the pole $q_{1}\neq p$; hence $V(B)\cap V(H)=\emptyset$. If $p=q_{i}$ for some $i\in[2]$, then $B-p$ is connected ($\overline{B}-p$ is connected, and every other vertex of $B$ belongs to a connected graph ${F}_{G}(\overline{B},z)$ with $z\in V(\overline{B})\setminus\{q_{1},q_{2}\}$) and contains the pole $q_{3-i}\neq p$, so it lies in a member of $\Ccal_{G}(p)$ other than $H$, and $V(B)\cap V(H)=\{p\}$.

The vertex sets of two distinct bulbs are also either disjoint or meet only in a common pole. Let ${\bf B}'=(B',q'_{1},q'_{2})$ be a bulb of $G$ other than ${\bf B}$, with block $\overline{B}'$. By the proof of \autoref{lem:bulbs_sequence}, the blocks of the bulbs and the poles of $G$ induce a path $\Phi$ of the block--cut-vertex tree of $G$. So the path of this tree from $\overline{B}$ to $\overline{B}'$ lies in $\Phi$, and its second vertex is a pole of $G$ in $\overline{B}$, that is, a pole $q_{i}$ of ${\bf B}$. Hence the connected components $K$ and $K'$ of $G-q_{i}$ that contain $\overline{B}-q_{i}$ and $\overline{B}'-q_{i}$ are distinct. The graph $B-q_{i}$ is connected (see above) and contains $\overline{B}-q_{i}$, so it lies in $K$. If $q_{i}$ is a pole of ${\bf B}'$, then, in the same way, $B'-q_{i}$ lies in $K'$, and $V(B)\cap V(B')=\{q_{i}\}$. Otherwise, $q_{i}\notin V(B')$, as the only poles of $G$ in $V(B')$ are $q'_{1}$ and $q'_{2}$; so the connected graph $B'$ lies in $K'$, and $V(B)\cap V(B')=\emptyset$.

Finally, the union of the graphs of all the attachments and bulbs of $G$ is $G$. Consider the block--cut-vertex tree of $G$. A block that is not the block of a bulb lies in ${F}_{G}(X,z)$ for the block $X$ of some bulb and a vertex $z$ of $X$ that is not a pole, or in a member of $\Ccal_{G}(p)$, for a pole $p$, that contains no other pole. Indeed, let $Z$ be such a block, and take a shortest path of the block--cut-vertex tree from $Z$ to a vertex of $\Phi$. If this path ends at the block $X$ of a bulb, then its vertex before $X$ is a vertex $z$ of $X$ that is not in $\Phi$, that is, not a pole, and $z$ separates $Z-z$ from $X-z$ in $G$; so $Z$ lies in ${F}_{G}(X,z)$. Otherwise, the path ends at a pole $p$, and its vertex before $p$ is a block $Y$ that contains $p$ and is not in $\Phi$. Let $M$ be the member of $\Ccal_{G}(p)$ that contains $Y$. The cut vertices of the path before $p$ are different from $p$, so all blocks of the path lie in $M$; in particular, $Z$ lies in $M$. As $M-p$ is connected, $Y$ is the only block of $M$ that contains $p$. If $M$ contained a pole $q\neq p$, then the path of the block--cut-vertex tree from $q$ to $p$ would lie in $\Phi$, and, in the same way, its block before $p$ would be a block of $M$ that contains $p$, that is, $Y$; this is a contradiction, as $Y$ is not in $\Phi$. So $(M,p)$ is a $p$-attachment of $G$, and $Z$ lies in its graph.

The next lemma describes the attachments at an internal pole $p$ of $G$: together, they form the $p$-stem of $G$.
At an extremal pole, one attachment may not be an apex caterpillar; it is the extremal attachment defined after the lemma.

\begin{lemma}
\label{lem:attachments_form_stem}
Let $G\in \Dcal$ and let $p$ be an internal pole of $G$.
 Then the union of the graphs of the $p$-attachments of $G$ is the graph of the $p$-stem of $G$.
 \end{lemma}

\begin{proof} 
Let $\textbf{B}_{1}$ and $\textbf{B}_{2}$ be the bulbs that have $p$ as a pole.
For every $i\in\{1,2\}$, let $G_{i}$ be the graph in $\Ccal_{G}(p)$ that contains the two poles of $\textbf{B}_{i}$; as the blocks of $\textbf{B}_{1}$ and $\textbf{B}_{2}$ are distinct and contain $p$, we have $G_{1}\neq G_{2}$.
As the block of $\textbf{B}_{i}$ is not weak, $(G_{i},p)$ is not an apex caterpillar, so, by \autoref{lem:two_non_apex_members}, every other member of $\Ccal_{G}(p)$, rooted at $p$, is an apex caterpillar. 

Let $(A,p)$ be a non-trivial $p$-attachment of $G$. As $A$ contains no pole other than $p$, $A$ is different from $G_{1}$ and $G_{2}$, so $(A,p)$ is a $p$-apex caterpillar of $G$.

Conversely, let $(H,p)$ be a $p$-apex caterpillar of $G$. Then $H$ is different from $G_{1}$ and $G_{2}$.
Every pole $q\neq p$ of $G$ belongs to $G_{1}$ or to $G_{2}$. Indeed, by \autoref{lem:bulbs_sequence}, there is a sequence of bulbs that starts with $\textbf{B}_{1}$ or $\textbf{B}_{2}$ and ends with a bulb that has $q$ as a pole, where any two consecutive bulbs share a pole different from $p$. As a block minus a vertex is connected, the union of the blocks of these bulbs, minus $p$, is a connected subgraph of $G-p$ that contains $q$ and meets $G_{1}$ or $G_{2}$.
Hence $H$ contains no pole other than $p$, and $(H,p)$ is a $p$-attachment of $G$.

Therefore the non-trivial $p$-attachments of $G$ are the $p$-apex caterpillars of $G$, and the union of the graphs of the $p$-attachments of $G$ is the graph of the $p$-stem of $G$ (if $G$ has no $p$-apex caterpillar, both are the graph with the single vertex $p$).
\end{proof}

Let $G\in \Dcal$ and let  $\Bcal=\langle {\bf B}_{1},{\bf B}_{2},\ldots,{\bf B}_{r}\rangle$ and  ${\cal P}=\langle p_{1},p_{2},\ldots,p_{r+1}\rangle$ be as in \autoref{lem:bulbs_sequence}.

For $j\in\{1,r+1\}$, the member of $\Ccal_{G}(p_{j})$ that contains the block of the bulb with pole $p_{j}$, rooted at $p_{j}$, is not an apex caterpillar, so, by \autoref{lem:two_non_apex_members}, at most one $p_{j}$-attachment of $G$ is not a $p_{j}$-apex caterpillar. We let ${\bf A}_{j}=(A_{j},p_{j})$ be this $p_{j}$-attachment, or the 1-graph whose graph has the single vertex $p_{j}$ if there is no such $p_{j}$-attachment.
 We call ${\bf A}_{1},{\bf A}_{r+1}$   \emph{the extremal attachments} of $G$ (for instance, the two extremal attachments of the graph in   \autoref{fig:blocks_bulbs_stems} are depicted in \darkorange{orange}).

An extremal attachment is \emph{trivial} if its graph contains only one vertex (its root).
A 1-graph is an \emph{abstract extremal attachment} if it is an extremal attachment of some graph in $\Dcal$.
For each $i\in[r+1]$, we denote by $\mathbf{T}_i=(T_{i},p_i)$ the $p_i$-stem of $G$.

By~\autoref{lem:attachments_form_stem}, for every internal pole $p_{i}$, $T_{i}$ is the union of the graphs of the $p_{i}$-attachments of $G$.
Let $j\in\{1,r+1\}$. By the definition of ${\bf A}_{j}$, every $p_{j}$-attachment of $G$ other than ${\bf A}_{j}$ is a $p_{j}$-apex caterpillar of $G$, so its graph is a subgraph of $T_{j}$. Conversely, as in the proof of \autoref{lem:attachments_form_stem}, every pole of $G$ other than $p_{j}$ belongs to the member of $\Ccal_{G}(p_{j})$ that contains the block of the bulb with pole $p_{j}$, and this member, rooted at $p_{j}$, is not an apex caterpillar. So every $p_{j}$-apex caterpillar of $G$ is a $p_{j}$-attachment of $G$, and $T_{j}$ is the union of the graphs of some $p_{j}$-attachments of $G$, or the graph with the single vertex $p_{j}$.
Hence the graph of every attachment of $G$ is a subgraph of the graph of some member of $\{{\bf A}_{1},{\bf  A}_{r+1}\}\cup
\{{\bf T}_{i} \mid i\in[r+1]\}$.
So $G$ is the union of the graphs of ${\bf B}_{1},\ldots,{\bf B}_{r}$, ${\bf T}_{1},\ldots,{\bf T}_{r+1}$, ${\bf A}_{1}$, and ${\bf A}_{r+1}$, and every vertex that belongs to two of these graphs is a pole of $G$ that is a root of both.

\begin{figure}[h]
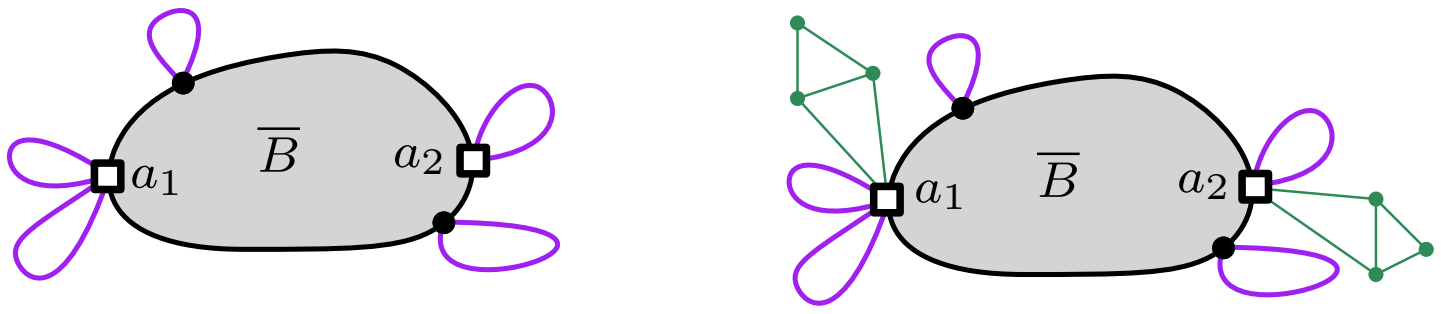

\begin{center}
\pwfigh{2cm}{g9ooneb_1}
\end{center}
\caption{Left: a graph $G$ as in the statement of \cref{lem:enhancement_one_block}.
 Right: the $(a_{1},a_{2})$-enhancement of $G$.}
\label{fig:enhancement}
\end{figure}

\paragraph{Enhancements.}
Given a graph $G$ and two distinct vertices $a_1,a_2\in V(G)$, we define the \emph{$(a_1,a_2)$-enhancement}
of $G$ as the graph obtained as follows: for every vertex $x\in \{a_1,a_2\}$, we identify with $x$ the root of a new copy of the rooted graph \raisebox{-2ex}{\pwfigh{.79cm}{k4minus}}, that is, $K_{4}$ minus an edge, rooted at a vertex of degree two (see \cref{fig:enhancement}).
If $G$ is a labeled graph with vertex set $[n]$, the two vertices of degree three of the copy at $a_{1}$ receive the labels $n+1$ and $n+2$, and its other vertex of degree two receives the label $n+3$; the vertices of the copy at $a_{2}$ receive the labels $n+4$, $n+5$, and $n+6$ in the same way.
 
\paragraph{The class $\ddot{\Dcal}.$}

A 2-graph $(B,v,u)$ is an \emph{abstract bulb} if it is a bulb of some graph in $\Dcal$.
The \emph{block} of an abstract bulb $(B,v,u)$ is the block of $B$ that contains $v$ and $u$; it is unique, because two blocks of a graph have at most one common vertex. If $(B,v,u)$ is a bulb of a graph $G\in\Dcal$, then the block of this bulb in $G$ contains $v$ and $u$, and it is a block of $B$, because a block of $G$ that is contained in $B$ is a block of $B$; so the two definitions agree.

We  define $\ddot{\Ccal}^{(k)}$ as the set of all 2-graphs $(G,p_{1},p_{k+1})$ for which there exist
 a sequence
 $\Tcal=\langle\mathbf{T}_{1},\ldots,\mathbf{T}_{k+1}\rangle$ of abstract stems
 where $\mathbf{T}_{i}=(T_{i},p_{i})$ for $i\in [k+1]$, and a sequence $\Bcal=\langle {\bf B}_{1},\ldots,{\bf B}_{k}\rangle$
 of abstract bulbs, where ${\bf B}_{i}=(B_{i},p_{i},p_{i+1})$ for $i\in [k]$, such that
 \begin{itemize}
\item the vertices $p_{1},\ldots,p_{k+1}$ are pairwise distinct, and every vertex that belongs to two of the graphs $B_{1},\ldots,B_{k}$, $T_{1},\ldots,T_{k+1}$ is a root of both of them, and

\item  $(\bigcup_{i\in[k]}B_{i})\cup(\bigcup_{i\in[k+1]}T_{i})=G$.

\end{itemize}
We also define $\ddot{\Dcal}=\bigcup_{k\geq 1}\ddot{\Ccal}^{(k)}$.

If $G\in\Dcal$ has $k$ bulbs and extremal poles $p_{1}$ and $p_{k+1}$, then the graph $G'$ obtained from $G$ by removing the vertices of its two extremal attachments other than their roots satisfies $(G',p_{1},p_{k+1})\in\ddot{\Ccal}^{(k)}$. In this sense, $\ddot{\Dcal}$ is a version of $\Dcal$ without the extremal attachments, in which the two extremal poles are distinguished.

The graphs of $\Dcal$ are counted with \autoref{th:structure} (\autoref{lem:gf_equalities} and \autoref{lem:unlabelled_gf_equalities}), not with the classes $\ddot{\Ccal}^{(k)}$. The generating function of $\ddot{\Dcal}$, also given in \autoref{lem:gf_equalities}, shows the sequences of stems and bulbs that give the dominant singularity of the generating function of $\Dcal$, and \autoref{sec:computer_checks} uses it as a test.
 With the results of the next subsections, of \autoref{sec:structure_of_bulbs} and of \autoref{sec:exact_counting}, we obtain the asymptotic enumeration of $\Dcal$. The connected graphs without bulbs are treated separately: \autoref{sec:graphs_without_bulbs} bounds their number, and \autoref{sec:asymptotic_enumeration} shows that they are negligible. So we also obtain the asymptotic enumeration of $\Ccal$.

\paragraph{Ends.}
Let $G\in\Dcal$, let $p$ be an extremal pole of $G$, and let $\overline{B}$ be the block of the bulb of $G$ with pole $p$. We call the 1-graph $(E,p)$, where $E={F}_{G}(\overline{B},p)$, the \emph{end} of $G$ at $p$.
The members of $\Ccal_{E}(p)$ are the members of $\Ccal_{G}(p)$ other than the one that contains $\overline{B}$, and, by \autoref{lem:two_non_apex_members}, at most one of them is not an apex caterpillar. So $E$ is the union of the graphs of the $p$-stem of $G$ (the union of the members of $\Ccal_{E}(p)$ that are apex caterpillars) and of the extremal attachment of $G$ at $p$, and these two 1-graphs are determined by $(E,p)$.
As $p$ is an extreme of $\overline{B}$, the 1-graph $(E,p)$ contains one of the graphs in
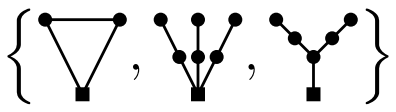
\[\left\{\dispgc{.6}{rroot1},\dispgc{.6}{rroot2},\dispgc{.6}{rroot3}\right\}\]
as a rooted minor. If $\overline{B}$ is a bridge and $q$ is the vertex of $\overline{B}$ other than $p$, then $E$ is not a caterpillar, because $\overline{B}$ is not weak and $E$ is the member of $\Ccal_{G}(q)$ that contains $p$, minus $q$.
A 1-graph is an \emph{abstract end} if it is an end of some graph in $\Dcal$.

\subsection{Abstract bulbs inside extremal attachments}

In this subsection we show that every non-trivial extremal attachment of a graph in $\Dcal$ is the union of the graph of an abstract bulb and of the graph of a stem (\autoref{lem:factorization_point}). The main tool is the enhancement of a graph, defined in \autoref{sec:decomposing_graphs}.

The next lemma describes a layout of pathwidth at most two near a non-bridge block $\overline{B}$: every non-trivial connected component of $G-V(\overline{B})$ lies before the second vertex of $\overline{B}$ or after its last vertex.
It is used to modify layouts in the proofs of \autoref{lem:enhancement_one_end} and \autoref{lem:enhancement_one_block}.

\begin{lemma}
\label{lem:components_around_block}
Let $G$ be a graph, let $\overline{B}$ be a non-bridge block of $G$, let $σ$ be a complete layout of $G$ of pathwidth at most two, and let $v_{s}$ and $v_{\ell}$ be the second and the last vertex of $\overline{B}$ in $σ$. Then every non-trivial connected component of $G-V(\overline{B})$ appears in $σ$ entirely before $v_{s}$ or entirely after $v_{\ell}$.
\end{lemma}

\begin{proof}
Every vertex $u$ that appears after $v_{s}$ and not after $v_{\ell}$ has at least two vertices of $\overline{B}$ in its support: at least two vertices of $\overline{B}$ appear before $u$, $v_{\ell}$ is at or after $u$, and, as $\overline{B}$ is 2-connected, at least two vertices of $\overline{B}$ before $u$ have a neighbor in $\overline{B}$ at or after $u$.

Now let $C$ be a non-trivial connected component of $G-V(\overline{B})$.
Suppose that $C$ contains some vertex that appears in $σ$ after $v_{s}$ and before $v_{\ell}$, and let $v$ be the last such vertex.
If $v$ is not the first vertex of $C$ in $σ$, then, as $C$ is connected, the support of $v$ contains a vertex of $C$, and also two vertices of $\overline{B}$, a contradiction.
If $v$ is the first vertex of $C$ in $σ$, then all other vertices of $C$ appear after $v_{\ell}$ and, as $C$ is connected and non-trivial, $v$ has a neighbor among them. Then the support of $v_{\ell}$ contains two vertices of $\overline{B}$ and the vertex $v$, a contradiction.

Suppose now that there is an edge $ab$ of $C$ such that $a$ appears in $σ$ before $v_{s}$ and $b$ appears in $σ$ after $v_{\ell}$. Then the support of $v_{\ell}$ contains two vertices of $\overline{B}$ and the vertex $a$, a contradiction.
As $C$ is connected, it appears entirely before $v_{s}$ or entirely after $v_{\ell}$.
\end{proof}

A \emph{leaf} of a graph is a vertex of degree one. A complete layout $σ$ of a graph $G$ is \emph{normalized} if, for every vertex $x$ of $G$ that is not a leaf, the leaves of $G$ adjacent to $x$ appear in $σ$ right after $x$.

\begin{observation}
\label{obs:normalized_layout}
Let $G$ be a graph in $\Ccal$.
Then $G$ has a normalized layout of pathwidth at most two.
\end{observation}

\begin{proof}
If $G$ has at most two vertices, every complete layout of $G$ is normalized and has pathwidth at most one. Otherwise, as $G$ is connected, the neighbor of a leaf is not a leaf.
Let $σ$ be a complete layout of $G$ of pathwidth at most two, and let $σ'$ be obtained from $σ$ by moving every leaf right after its neighbor. In $σ'$, a leaf is in no support, because its neighbor appears before it.
Let $u$ be a vertex that is not a leaf. If $z$ is in the support of $u$ in $σ'$, then $z$ is not a leaf, $z$ appears before $u$ also in $σ$, and $z$ has a neighbor at or after $u$ that is not a leaf (a leaf adjacent to $z$ appears right after $z$, so before $u$); hence $z$ is in the support of $u$ in $σ$.
Now let $\ell$ be a leaf with neighbor $x$, and let $S$ be the set of the vertices that are not leaves, appear before $x$, and have a neighbor after $x$ that is not a leaf. The support of $\ell$ in $σ'$ is $S\cup\{x\}$. If $\ell$ appears after $x$ in $σ$, then $S\cup\{x\}$ is contained in the support, in $σ$, of the vertex that follows $x$. If $\ell$ appears before $x$ in $σ$, then $S\cup\{\ell\}$ is contained in the support of $x$ in $σ$, so $|S|\leq 1$. In both cases, the support of $\ell$ in $σ'$ has at most two vertices.
\end{proof}

Let $X$ be a connected graph, and let $\overline{B}$ be a non-bridge block of $X$ all of whose flaps are apex caterpillars. Then every connected component $C$ of $X-V(\overline{B})$ is a caterpillar, and $C$ has exactly one neighbor in $\overline{B}$, which we denote by $w_{C}$.
We call $C$ \emph{significant} if it is non-trivial, that is, if it has at least two vertices; otherwise $C$ consists of a leaf of $X$ adjacent to $w_{C}$.
For a caterpillar $C$, we denote by $λ_{C}$ a complete layout of $C$ of pathwidth at most one; it exists by \autoref{lem:pw1_caterpillars} and \autoref{prop:pw_layouts}.
In the proofs below, the support of a vertex is always taken in the layout under consideration.

The next lemma shows how to attach a copy of \raisebox{-2ex}{\pwfigh{.79cm}{k4minus}} to a vertex $a'$ of $\overline{B}$ at the end of a layout, without increasing the pathwidth.
In the proof of \autoref{lem:enhancement_one_block}, a second copy is attached at the beginning of the layout.

\begin{lemma}
\label{lem:enhancement_one_end}
Let $X$ be a connected graph with a non-bridge block $\overline{B}$ all of whose flaps are apex caterpillars, and let $τ$ be a complete layout of $X$ of pathwidth at most two whose first vertex $a$ belongs to $\overline{B}$. Then there is a vertex $a'\in V(\overline{B})\setminus\{a\}$ such that the graph obtained from $X$ by identifying $a'$ with the root of a copy of \raisebox{-2ex}{\pwfigh{.79cm}{k4minus}} has a complete layout of pathwidth at most two whose first vertex is $a$.
\end{lemma}

\begin{proof}
We modify $τ$ twice. First, we move every leaf of $X$ right after its neighbor; by the proof of \autoref{obs:normalized_layout}, the pathwidth does not increase, and $a$ remains the first vertex, as it is not a leaf. Second, for every significant component $C$ with $w_{C}=a$ that appears after the last vertex of $\overline{B}$, we remove the vertices of $C$ and we insert $λ_{C}$ right after $a$ and the leaves adjacent to $a$. The support of a vertex of such a component consists of $a$ and at most one vertex of the component, and no other support increases.

Now let $v_{\ell}$ be the last vertex of $\overline{B}$ in $τ$, let $\mathcal{K}$ be the set of the significant components that appear after $v_{\ell}$, and let $W=\{w_{C}\mid C\in\mathcal{K}\}$.
By \autoref{lem:components_around_block}, the vertices after $v_{\ell}$ are the leaves adjacent to $v_{\ell}$ and the vertices of the components in $\mathcal{K}$.
The vertices of $W$ belong to the support of the vertex that follows $v_{\ell}$, so $|W|\leq 2$, and $a\notin W$ by the second modification of $τ$.
For $w\in W$, let
\begin{equation}\label{eq:def_h_wi}
H_{w}=X\Big[\{w\}\cup\bigcup\{V(C)\mid C\in\mathcal{K},\ w_{C}=w\}\Big].
\end{equation}
\begin{itemize}
\item If $W=\emptyset$, we set $a'=v_{\ell}$ and $τ'=τ$.
\item If $W=\{w\}$, we set $a'=w$ and $τ'=τ|_{V(X)\setminus V(H_{w}-w)}\oplus λ_{C_{1}}\oplus\cdots\oplus λ_{C_{r}}$, where $C_{1},\ldots,C_{r}$ are the components of $H_{w}-w$.
\item If $W=\{w_{1},w_{2}\}$, then, for some $i\in[2]$, every vertex of $H_{w_{i}}$ has a support of size at most one in $τ|_{V(H_{w_{i}})}$.
Otherwise, for $i\in[2]$, some vertex $x_{i}$ of $H_{w_{i}}-w_{i}$ has a support of size two in $τ|_{V(H_{w_{i}})}$; we may assume that $x_{1}$ appears before $x_{2}$. Then the support of $x_{1}$ in $τ$ contains two vertices of $H_{w_{1}}$, and also a vertex of $H_{w_{2}}$, because $H_{w_{2}}$ is connected, $w_{2}$ appears before $x_{1}$, and $x_{2}$ appears after $x_{1}$; a contradiction.
We may assume that this holds for $i=1$. We set $a'=w_{2}$ and
\begin{equation}\label{eq:new_layout}
τ'=τ|_{V(X)\setminus V((H_{w_{1}}-w_{1})\cup(H_{w_{2}}-w_{2}))}\oplus τ|_{V(H_{w_{1}}-w_{1})}\oplus λ_{C_{1}}\oplus\cdots\oplus λ_{C_{r}},
\end{equation}
where $C_{1},\ldots,C_{r}$ are the components of $H_{w_{2}}-w_{2}$.
\end{itemize}
In each case $a'\neq a$ (if $W=\emptyset$, because $\overline{B}$ has at least three vertices). The sequence $τ'$ is a complete layout of $X$ of pathwidth at most two whose first vertex is $a$: the support of a vertex of the components laid out last is contained in a set that consists of $a'$ and one vertex of its component; in the third case, the support of a vertex of $H_{w_{1}}-w_{1}$ consists of $w_{2}$ and at most one vertex of $H_{w_{1}}$; the other supports do not increase. Also, for every vertex $u$ that appears after $a'$ in $τ'$, the support of $u$ together with $a'$ has at most two vertices. Indeed, if $u$ belongs to one of the components laid out last, this follows from the previous sentence; otherwise $a'$ belongs to the support of $u$, because $a'$ has a neighbor among the last vertices of $τ'$ (if $W=\emptyset$, the vertices after $a'=v_{\ell}$ are leaves adjacent to $v_{\ell}$).

Let $z'$ and $p'$ be the vertices of degree three of the copy of \raisebox{-2ex}{\pwfigh{.79cm}{k4minus}} whose root is identified with $a'$, and let $q'$ be its other vertex of degree two. In the layout $τ'\oplus\langle z',p',q'\rangle$, the supports of $z'$, $p'$, $q'$ are $\{a'\}$, $\{a',z'\}$, $\{z',p'\}$, and the support of every other vertex $u$ is its support in $τ'$, together with $a'$ if $u$ appears after $a'$; so it has at most two vertices. The first vertex of this layout is $a$.
\end{proof}

\begin{figure}[h]
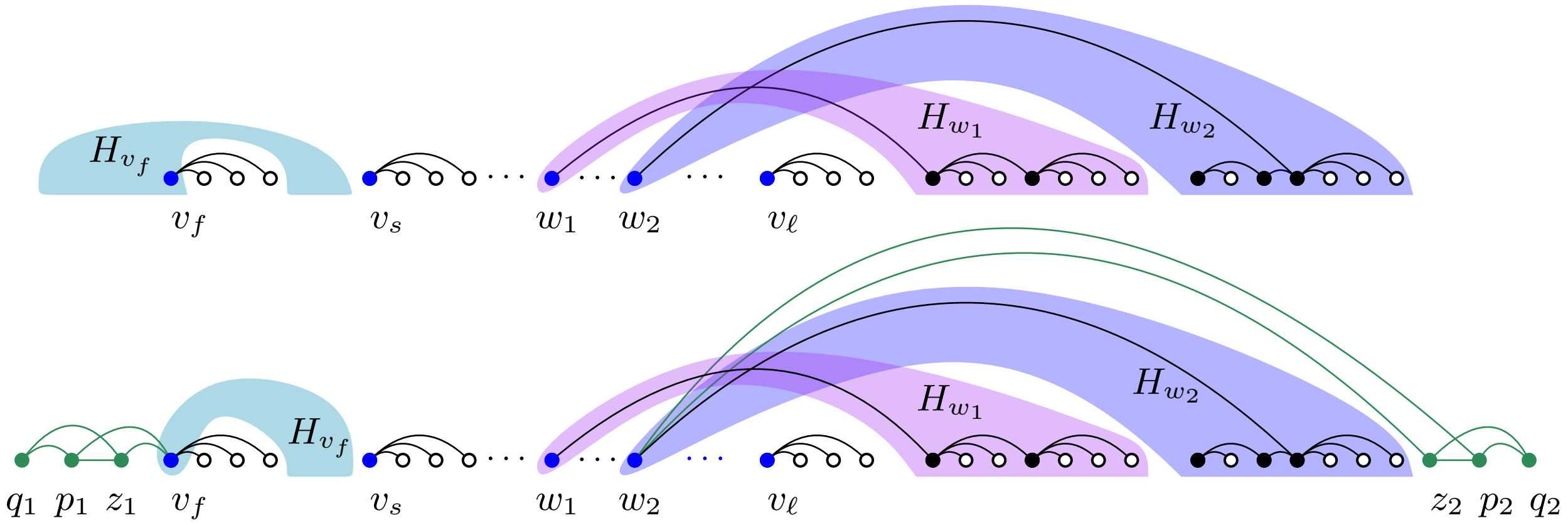

\begin{center}
\resizebox{\textwidth}{!}{\pwfig{pro_1_sim}}
\end{center}
\caption{A visualization of the proof of \cref{lem:enhancement_one_block}, in Case~A of Step~1 and, for the choice of $a_{2}$, in the case $W=\{w_{1},w_{2}\}$ of the proof of \cref{lem:enhancement_one_end}, with a layout of $G$ (top) and of $G^*$ (bottom).
$H_{v_{f}}$ is ${F}_{G}(\overline{B},v_{f})$, the union of the graphs of the $v_{f}$-flaps of $\overline{B}$.
The \blue{blue} vertices are vertices of $\overline{B}$.
The white vertices are leaves of $G$.}
\label{fig:enhancement_one_block_proof}
\end{figure}

The next lemma shows that, after an enhancement at two of its vertices, a non-bridge block whose flaps are all apex caterpillars becomes the block of the unique bulb of a graph of $\Dcal$.
The proof uses \autoref{lem:components_around_block} and \autoref{lem:enhancement_one_end}; see \autoref{fig:enhancement_one_block_proof}.

\begin{lemma}
\label{lem:enhancement_one_block}
Let $G\in \Ccal$ contain a non-bridge block $\overline{B}$ all of whose flaps are apex caterpillars.
Then $\overline{B}$ contains two distinct vertices $a_{1}$ and $a_{2}$ such that the $(a_1,a_2)$-enhancement $G^*$ of $G$ is a graph of $\Dcal$ and $\overline{B}$ is the block of the unique bulb of $G^*$.
\end{lemma}

\begin{proof}
We use the notation introduced before \autoref{lem:enhancement_one_end}, with $X=G$.
Let $σ$ be a normalized complete layout of $G$ of pathwidth at most two (\autoref{obs:normalized_layout}), and let $v_{f}$, $v_{s}$, and $v_{\ell}$ be the first, the second, and the last vertex of $\overline{B}$ in $σ$.
By \autoref{lem:components_around_block}, every significant component appears in $σ$ either before $v_{s}$ or after $v_{\ell}$.
We use the following facts.
\begin{enumerate}[label=(\arabic*)]
\item Every vertex that appears before $v_{f}$ belongs to a significant component that appears before $v_{s}$. Indeed, such a vertex is not in $\overline{B}$, and it is not a leaf adjacent to a vertex of $\overline{B}$, because such a leaf appears right after its neighbor.
\item Each of $v_{f}$ and $v_{s}$ has a neighbor in $\overline{B}$ that appears after $v_{s}$, because it has at least two neighbors in the 2-connected graph $\overline{B}$, and $v_{f}$ is the only vertex of $\overline{B}$ before $v_{s}$.
\item Every significant component $C$ that appears before $v_{s}$ satisfies $w_{C}\in\{v_{f},v_{s}\}$. Otherwise $w_{C}$ appears after $v_{s}$, and the support of the vertex that follows $v_{s}$ contains $v_{f}$, $v_{s}$ (by (2)), and the neighbors of $w_{C}$ in $C$; a contradiction.
\item Let $\mathcal{S}$ (resp.\ $\mathcal{F}$) be the set of the significant components $C$ that appear before $v_{s}$ with $w_{C}=v_{s}$ (resp.\ $w_{C}=v_{f}$). The support of $v_{s}$ contains $v_{f}$ and every vertex of a component of $\mathcal{S}$ that is adjacent to $v_{s}$. Therefore $|\mathcal{S}|\leq 1$, and if $\mathcal{S}=\{C_{s}\}$, then $v_{s}$ has exactly one neighbor $c_{s}$ in $C_{s}$.
\item Let $C$ be a significant component. Every vertex $u$ that appears after the first vertex of $C$ and not after the last vertex of $V(C)\cup\{w_{C}\}$ has a vertex of $C$ in its support: if $C$ has vertices before $u$ and at or after $u$, some edge of $C$ joins them; otherwise all vertices of $C$ are before $u$, and $w_{C}$ is at or after $u$.
\end{enumerate}
By (1) and (3), the vertices that appear before $v_{s}$ are $v_{f}$, the leaves adjacent to $v_{f}$, and the vertices of the components in $\mathcal{S}\cup\mathcal{F}$.

\medskip
\noindent\emph{Step 1: a layout whose first vertex belongs to $\overline{B}$.}
We define a complete layout $τ$ of $G$ of pathwidth at most two whose first vertex is $v_{f}$ or $v_{s}$. In each case, $R$ is the set of the vertices of $G$ that are not listed explicitly; they appear in $τ$ in the order of $σ$.

\emph{Case A: $\mathcal{S}=\emptyset$.} Let $\mathcal{F}=\{C_{1},\ldots,C_{k}\}$ and
$τ=\langle v_{f}\rangle\oplus λ_{C_{1}}\oplus\cdots\oplus λ_{C_{k}}\oplus σ|_{R}$.
The support of a vertex of $C_{i}$ consists of $v_{f}$ and at most one vertex of $C_{i}$, because the vertices of $C_{i}$ have neighbors only in $V(C_{i})\cup\{v_{f}\}$.
By (1), every vertex $u\in R$ appears after $v_{f}$ in $σ$. So the vertices of $R\cup\{v_{f}\}$ that appear before $u$ are the same in $σ$ and in $τ$, and, as no vertex of $R$ is adjacent to a vertex of $C_{i}$, the support of $u$ in $τ$ is contained in its support in $σ$.

\emph{Case B: $\mathcal{S}=\{C_{s}\}$ and $\mathcal{F}=\emptyset$.} Let
$τ=\langle v_{s}\rangle\oplus λ_{C_{s}}\oplus σ|_{R}$.
The support of a vertex of $C_{s}$ consists of $v_{s}$ and at most one vertex of $C_{s}$.
The vertices of $R$ that appear before $v_{s}$ in $σ$ are $v_{f}$, whose support is $\{v_{s}\}$, and the leaves adjacent to $v_{f}$, whose support is $\{v_{s},v_{f}\}$.
For every other vertex $u\in R$, the vertices that appear before $u$ are the same in $σ$ and in $τ$, so the support of $u$ is the same.

\emph{Case C: $\mathcal{S}=\{C_{s}\}$ and $\mathcal{F}\neq\emptyset$.} We first show that one of the following holds.
\begin{itemize}
\item[(i)] Every vertex that appears in $σ$ after the first vertex of $C_{s}$ and not after $v_{s}$ has at most one vertex of $C_{s}$ in its support.
\item[(ii)] $\mathcal{F}=\{C_{f}\}$, all vertices of $C_{f}$ appear before $v_{f}$, and every vertex that appears in $σ$ after the first vertex of $C_{f}$ and not after $v_{f}$ has at most one vertex of $C_{f}$ in its support.
\end{itemize}
Let $x_{s}$ be the first vertex of $C_{s}$. If $x_{s}$ appears after $v_{f}$, then (i) holds, because, by (2), the support of every vertex that appears after $x_{s}$ and not after $v_{s}$ contains $v_{f}$.
Suppose now that $x_{s}$ appears before $v_{f}$. By (5), every vertex after $x_{s}$ and not after $v_{s}$ has a vertex of $C_{s}$ in its support.
If a component $C\in\mathcal{F}$ has a vertex after $v_{f}$, then, by (5), some vertex after $v_{f}$ and before $v_{s}$ has a vertex of $C$ in its support; its support also contains $v_{f}$ and a vertex of $C_{s}$, a contradiction.
So all components of $\mathcal{F}$ appear before $v_{f}$, and, by (5), the support of $v_{f}$ contains a vertex of $C_{s}$ and a vertex of each component of $\mathcal{F}$. Hence $\mathcal{F}=\{C_{f}\}$.
Let $x_{f}$ be the first vertex of $C_{f}$. If $x_{s}$ appears before $x_{f}$, then (ii) holds, because every vertex after $x_{f}$ and not after $v_{f}$ has a vertex of $C_{s}$ in its support.
If $x_{f}$ appears before $x_{s}$, then (i) holds, because every vertex after $x_{s}$ and not after $v_{f}$ has a vertex of $C_{f}$ in its support (by (5)), and every vertex after $v_{f}$ and not after $v_{s}$ has $v_{f}$ in its support.

If (i) holds, let $\mathcal{F}=\{C_{1},\ldots,C_{k}\}$ and
$τ=\langle v_{f}\rangle\oplus λ_{C_{1}}\oplus\cdots\oplus λ_{C_{k}}\oplus σ|_{V(C_{s})}\oplus σ|_{R}$.
The supports of the vertices of the $C_{i}$ are as in Case A.
The support of a vertex $u$ of $C_{s}$ consists of $v_{f}$ and of the vertices of $C_{s}$ in the support of $u$ in $σ$; by (i), there is at most one such vertex.
The vertices of $R$ before $v_{s}$ in $σ$ are the leaves adjacent to $v_{f}$, whose support is $\{v_{f},c_{s}\}$; every other vertex of $R$ has the same support as in $σ$.

If (ii) holds, let
$τ=\langle v_{s}\rangle\oplus λ_{C_{s}}\oplus σ|_{V(C_{f})}\oplus\langle v_{f}\rangle\oplus σ|_{R}$.
The supports of the vertices of $C_{s}$ are as in Case B.
As $C_{f}$ appears before $v_{f}$ also in $σ$, the support of a vertex $u$ of $C_{f}$, and also of $u=v_{f}$, consists of $v_{s}$ and of the vertices of $C_{f}$ in the support of $u$ in $σ$; by (ii), there is at most one such vertex.
The leaves adjacent to $v_{f}$ have support $\{v_{s},v_{f}\}$, and every other vertex of $R$ has the same support as in $σ$.

In all cases, $τ$ is a complete layout of $G$ of pathwidth at most two, and its first vertex, which we denote by $a_{1}$, belongs to $\overline{B}$.

\medskip
\noindent\emph{Step 2: the vertex $a_{2}$.}
By \autoref{lem:enhancement_one_end}, applied to $G$, $\overline{B}$, and $τ$, there is a vertex $a_{2}\in V(\overline{B})\setminus\{a_{1}\}$ such that the graph $G'$ obtained from $G$ by identifying $a_{2}$ with the root of a copy of \raisebox{-2ex}{\pwfigh{.79cm}{k4minus}} has a complete layout $τ'$ of pathwidth at most two whose first vertex is $a_{1}$. In this copy, let $p_{2}$ and $z_{2}$ be the vertices of degree three.

\medskip
\noindent\emph{Step 3: the enhancement.}
The $(a_{1},a_{2})$-enhancement $G^{*}$ of $G$ is obtained from $G'$ by identifying $a_{1}$ with the root of another copy of \raisebox{-2ex}{\pwfigh{.79cm}{k4minus}}; in this copy, let $p_{1}$ and $z_{1}$ be the vertices of degree three, and let $q_{1}$ be the other vertex of degree two.
In the layout $\langle q_{1},p_{1},z_{1}\rangle\oplus τ'$ of $G^{*}$, the supports of $p_{1}$, $z_{1}$, $a_{1}$ are $\{q_{1}\}$, $\{q_{1},p_{1}\}$, $\{p_{1},z_{1}\}$, and the support of every other vertex is its support in $τ'$. Hence $\pw(G^{*})\leq 2$.

\medskip
\noindent\emph{Step 4: the bulb of $G^{*}$.}
The block $\overline{B}$ of $G$ is a block of $G^{*}$. For $i\in[2]$, the 1-graph $(F_{G^{*}}(\overline{B},a_{i}),a_{i})$ contains the triangle $a_{i}p_{i}z_{i}$, so $a_{i}$ is an extreme of $\overline{B}$.
By \autoref{lem:block_two_poles}, $\overline{B}$ has no other extreme, so $\overline{B}$ is an internal block of $G^{*}$ with extremes $a_{1}$ and $a_{2}$.
It is not weak: for $i\in[2]$, the member of $\Ccal_{G^{*}}(a_{i})$ that contains $a_{3-i}$, minus $a_{i}$, contains the triangle $a_{3-i}p_{3-i}z_{3-i}$, so it is not a caterpillar.
Hence the $(a_{1},a_{2})$-extension of $\overline{B}$ is a bulb of $G^{*}$.
No other block of $G^{*}$ is the block of a bulb. For $i\in[2]$, the copy of \raisebox{-2ex}{\pwfigh{.79cm}{k4minus}} at $a_{i}$ has at most one extreme, namely $a_{i}$. Every other block $B'$ is a block of $G[V(C)\cup\{w_{C}\}]$ for a component $C$ of $G-V(\overline{B})$. Let $x$ be the vertex of $B'$ that separates $B'-x$ from $\overline{B}$ (possibly $x=w_{C}$). The vertex $x$ is an extreme of $B'$, because ${F}_{G^{*}}(B',x)$ contains the 2-connected graph $\overline{B}$. If $B'$ is internal, its extremes are $x$ and another vertex $y$, and the member of $\Ccal_{G^{*}}(x)$ that contains $y$, minus $x$, is a connected subgraph of the caterpillar $C$, hence a caterpillar; so $B'$ is weak.
Therefore $\overline{B}$ is the block of the unique bulb of $G^{*}$. As $G^{*}$ is connected and $\pw(G^{*})\leq 2$, we obtain $G^{*}\in\Dcal$.
\end{proof}

\begin{figure}[h]
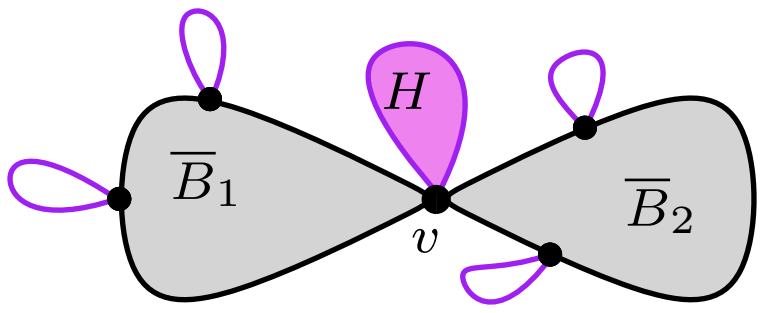

\begin{center}
\pwfigh{2cm}{proccase1}
\end{center}
\caption{The graph $G$ in the statement of \cref{lem:enhancement_two_blocks}; the graph $H$ is defined in the proof of this lemma.}
\label{fig:enhancement_two_blocks}
\end{figure}

The next lemma is the version of \autoref{lem:enhancement_one_block} for two blocks with a common vertex (see \cref{fig:enhancement_two_blocks}): after an enhancement, the two blocks become the blocks of the two bulbs of a graph of $\Dcal$.
It is used in the proof of \autoref{lem:factorization_point}.

\begin{lemma}
\label{lem:enhancement_two_blocks}
Let $G\in\Ccal$ contain two non-bridge blocks $\overline{B}_{1}$ and $\overline{B}_{2}$ with a common vertex $v$ such that, for $i\in[2]$, every flap of $\overline{B}_{i}$ that does not contain $\overline{B}_{3-i}$ is an apex caterpillar.
Then there are vertices $a_{1}\in V(\overline{B}_{1})\setminus\{v\}$ and $a_{2}\in V(\overline{B}_{2})\setminus\{v\}$ such that the $(a_{1},a_{2})$-enhancement $G^{*}$ of $G$ belongs to $\Dcal$.
The graph $G^{*}$ has exactly two bulbs; their blocks are $\overline{B}_{1}$, with poles $a_{1}$ and $v$, and $\overline{B}_{2}$, with poles $v$ and $a_{2}$.
\end{lemma}

\begin{proof}
For $i\in[2]$, let $K_{i}$ be the connected component of $G-v$ that contains $\overline{B}_{i}-v$, and let $X_{i}=G[V(K_{i})\cup\{v\}]$.
Let $H$ be the union of the other members of $\Ccal_{G}(v)$. They are flaps of $\overline{B}_{1}$ that do not contain $\overline{B}_{2}$, so they are apex caterpillars, and every connected component of $H-v$ is a caterpillar.

Let $σ$ be a complete layout of $G$ of pathwidth at most two and, for $i\in[2]$, let $s_{i}$ and $\ell_{i}$ be the second and the last vertex of $\overline{B}_{i}$ in $σ$.
As $\overline{B}_{1}$ and $\overline{B}_{2}$ meet only in $v$, $K_{3-i}$ is the connected component of $G-V(\overline{B}_{i})$ that contains $\overline{B}_{3-i}-v$; by \autoref{lem:components_around_block}, it appears in $σ$ entirely before $s_{i}$ or entirely after $\ell_{i}$.
Suppose that $K_{2}$ appears before $s_{1}$. Then $v$ is the first vertex of $\overline{B}_{1}$: otherwise $v$ is at or after $s_{1}$, and the support of $s_{1}$ contains the first vertex of $\overline{B}_{1}$ and the neighbors of $v$ in $\overline{B}_{2}$, of which there are at least two. So all vertices of $\overline{B}_{2}$ appear before $s_{1}$, and $K_{1}$, which contains $s_{1}$, appears after $\ell_{2}$.
Exchanging the indices if necessary, we may therefore assume that $K_{2}$ appears after $\ell_{1}$.
Then $v$, which belongs to $\overline{B}_{1}$, appears before all vertices of $K_{2}$, so $s_{2}$ belongs to $K_{2}$; and $K_{1}$, which contains vertices of $\overline{B}_{1}$ that appear before $s_{2}$, appears before $s_{2}$.

\emph{A layout of $X_{2}\cup H$ with first vertex $v$.}
Let $C_{1},\ldots,C_{m}$ be the connected components of $H-v$, and let $τ_{2}=\langle v\rangle\oplus λ_{C_{1}}\oplus\cdots\oplus λ_{C_{m}}\oplus σ|_{V(K_{2})}$.
The support of a vertex of $C_{j}$ consists of $v$ and at most one vertex of $C_{j}$. The support of a vertex $u$ of $K_{2}$ is contained in its support in $σ$, because $v$ appears before $u$ also in $σ$. So $τ_{2}$ has pathwidth at most two.

\emph{A layout of $X_{1}$ with first vertex $v$.}
For every vertex $u$ of $G$, let $D_{u}$ be the set that consists of $u$ and of the vertices of its support in $σ$. The sets $D_{u}$, in the order of $σ$, form a path decomposition of $G$ of width at most two: a vertex $w$ belongs to $D_{w}$ and to the sets $D_{u}$ for the vertices $u$ after $w$ up to its last neighbor, and an edge $wy$, where $w$ appears before $y$, is contained in $D_{y}$.
All vertices of $X_{1}$ appear before $s_{2}$, and $v\in D_{s_{2}}$, because $v$ has a neighbor in $\overline{B}_{2}$ at or after $s_{2}$. So the sets $D_{u}\cap V(X_{1})$, for $u$ from the first vertex of $σ$ up to $s_{2}$, form a path decomposition of $X_{1}$ of width at most two whose last set contains $v$.
We reverse this sequence of sets, and we order the vertices of $X_{1}$ by the first set that contains them, with $v$ first. This gives a complete layout $τ_{1}$ of $X_{1}$ of pathwidth at most two whose first vertex is $v$: if $D$ is the first set that contains a vertex $u$, then the support of $u$ is contained in $D\setminus\{u\}$.

\emph{The enhancement.}
The flaps of $\overline{B}_{1}$ in $X_{1}$ and the flaps of $\overline{B}_{2}$ in $X_{2}\cup H$ are flaps in $G$ that do not contain $\overline{B}_{2}$ and $\overline{B}_{1}$, respectively, so they are apex caterpillars.
By \autoref{lem:enhancement_one_end}, applied to $X_{1}$, $\overline{B}_{1}$, $τ_{1}$ and to $X_{2}\cup H$, $\overline{B}_{2}$, $τ_{2}$, there are vertices $a_{i}\in V(\overline{B}_{i})\setminus\{v\}$, $i\in[2]$, such that the graphs $X^{*}_{1}$ and $X^{*}_{2}$, obtained from $X_{1}$ and from $X_{2}\cup H$ by identifying $a_{1}$ and $a_{2}$, respectively, with the root of a copy of \raisebox{-2ex}{\pwfigh{.79cm}{k4minus}}, have complete layouts of pathwidth at most two with first vertex $v$.
As above, these layouts give path decompositions of $X^{*}_{1}$ and $X^{*}_{2}$ of width at most two whose first sets contain $v$. The reverse of the path decomposition of $X^{*}_{1}$, followed by the path decomposition of $X^{*}_{2}$, is a path decomposition of $G^{*}=X^{*}_{1}\cup X^{*}_{2}$ of width at most two, because $X^{*}_{1}$ and $X^{*}_{2}$ have only $v$ in common. Hence $\pw(G^{*})\leq 2$.

\emph{The bulbs of $G^{*}$.}
For $i\in[2]$, $a_{i}$ and $v$ are extremes of $\overline{B}_{i}$ in $G^{*}$: ${F}_{G^{*}}(\overline{B}_{i},a_{i})$ contains the triangle of the copy at $a_{i}$, and ${F}_{G^{*}}(\overline{B}_{i},v)$ contains the 2-connected graph $\overline{B}_{3-i}$. By \autoref{lem:block_two_poles}, $\overline{B}_{i}$ is an internal block of $G^{*}$ with extremes $a_{i}$ and $v$.
It is not weak: the member of $\Ccal_{G^{*}}(a_{i})$ that contains $v$ contains $\overline{B}_{3-i}$, and the member of $\Ccal_{G^{*}}(v)$ that contains $a_{i}$ contains the triangle of the copy at $a_{i}$, so, after removing their roots, both contain a cycle.
As in Step~4 of the proof of \autoref{lem:enhancement_one_block}, no other block of $G^{*}$ is the block of a bulb. Hence $G^{*}\in\Ccal^{(2)}\subseteq\Dcal$.
\end{proof}

\begin{figure}[h]
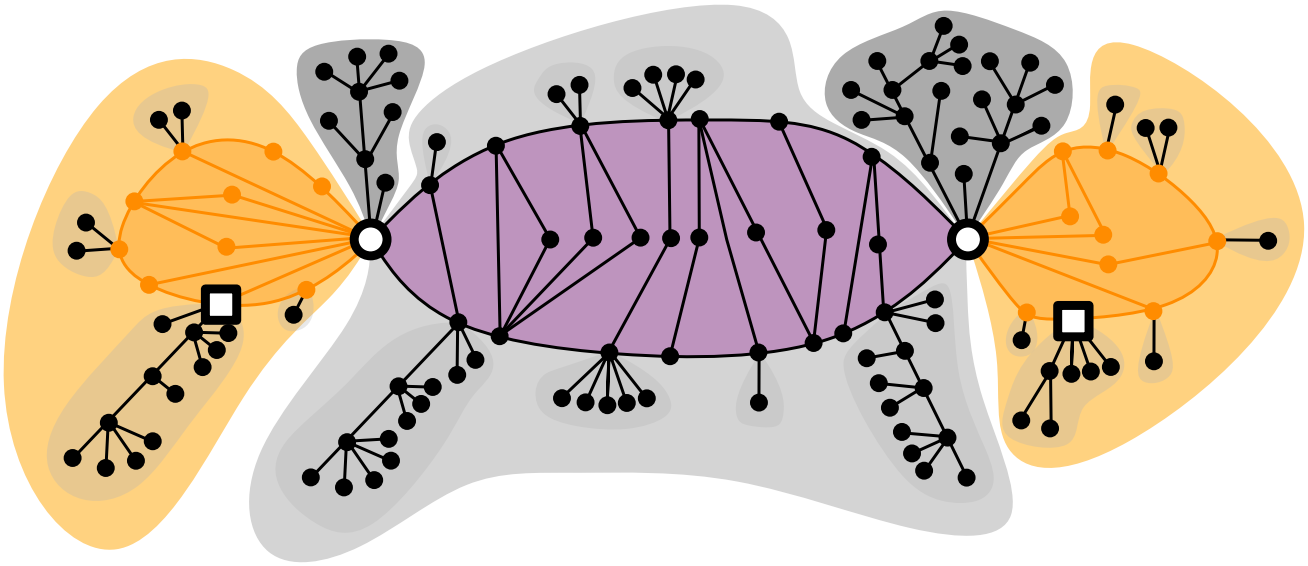

\begin{center}
\scalebox{1.4}{\pwfig{bulbestemex}}
\end{center}
\caption{A graph $G$ with a single bulb. Its block is depicted in \purple{purple}, its poles are drawn as white disks, and its extension is depicted in light gray.
Each of the two blocks depicted in dark \darkorange{orange} has only one extreme, a pole of $G$, so it is not an internal block.
The two parts depicted in light \darkorange{orange} are the extremal attachments of $G$, and the vertices drawn as white squares are factorization vertices of them.
The non-trivial stems of $G$ rooted at the poles are shaded in dark gray, and the other non-trivial stems in light gray.}
\label{fig:internal_blocks}
\end{figure}

Let $G\in \Dcal$ and let $\mathbf{A}=(A,x)$ be an extremal attachment of $G$.
If $\mathbf{A}$ is not trivial, a \emph{factorization vertex} of $\mathbf{A}$ is a vertex $t\in V(A)\setminus\{x\}$ such that, for some abstract bulb $\mathbf{B}=(B,x,t)$, $A$ is the union of $B$ and the graph of the $t$-stem of $G$. If $\mathbf{A}$ is trivial, we say that $x$ is the factorization vertex of $\mathbf{A}$.
For instance, in \cref{fig:blocks_bulbs_stems}, the vertices in the black squares are factorization vertices of the two extremal attachments; in \cref{fig:internal_blocks}, so are the vertices drawn as white squares.

\begin{figure}[h]
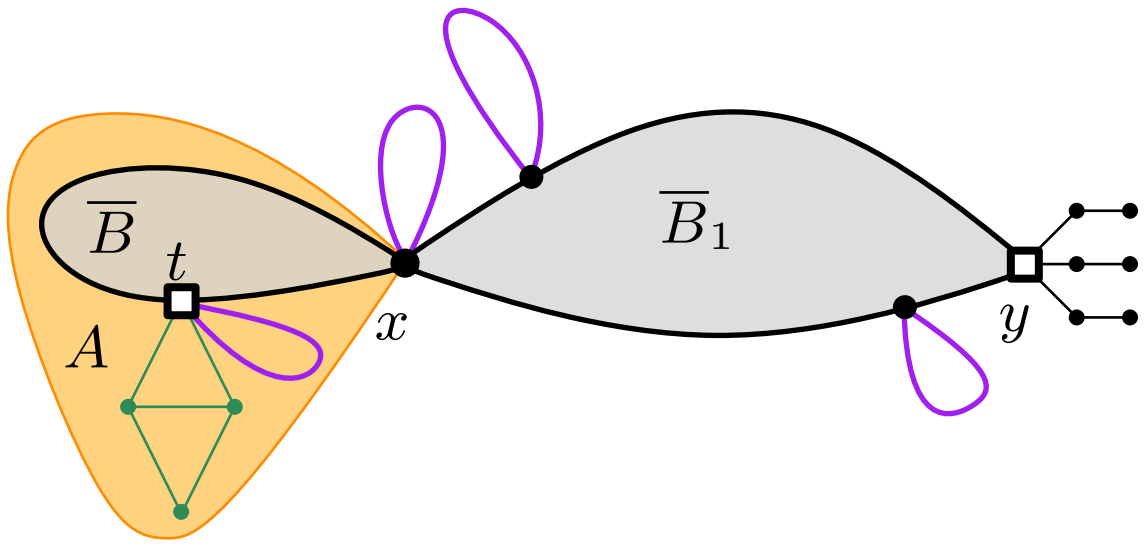

\begin{center}
\scalebox{1.25}{\pwfig{bulbenha}}
\end{center}
\caption{Visualization of the proof of \cref{lem:factorization_point}: the extremal attachment $\mathbf{A}=(A,x)$ (\darkorange{orange}), the flaps (\textcolor{pwFlap}{purple}), the copy of $R$ at $y$, and the copy of $K_{4}$ minus an edge at $t$ (\textcolor{pwGadget}{sea green}).}
\label{fig:factorization_point_proof}
\end{figure}

The next lemma shows that every extremal attachment has a factorization vertex, that is, every non-trivial extremal attachment is the union of the graph of an abstract bulb and of the graph of a stem.
The proof finds the bulb with an enhancement, by \autoref{lem:enhancement_two_blocks}.

\begin{lemma}
\label{lem:factorization_point}
Every extremal attachment $\mathbf{A}=(A,x)$ of a graph $G\in \Dcal$ has at least one factorization vertex.
\end{lemma}

\begin{proof}
If $\mathbf{A}$ is trivial, $x$ is its factorization vertex. Suppose that $\mathbf{A}$ is not trivial. Then $x$ is an extremal pole of $G$; let ${\bf B}_{1}=(B_{1},x,y)$ be the bulb of $G$ with pole $x$, and let $\overline{B}_{1}$ be its block (see \cref{fig:factorization_point_proof}).
By the definition of ${\bf A}$, $A$ is a member of $\Ccal_{G}(x)$, so $A-x$ is connected, and $x$ belongs to a unique block $\overline{B}$ of $A$.

For every $z\in V(\overline{B})\setminus\{x\}$, every $z$-flap of $\overline{B}$ is an apex caterpillar.
Otherwise, by \autoref{obs:non_apex_member}, $z$ is an extreme of $\overline{B}$, and so is $x$, because the member of $\Ccal_{G}(x)$ that contains $\overline{B}_{1}$ is an $x$-flap of $\overline{B}$ that is not an apex caterpillar (\autoref{lem:member_with_bulb}).
So $\overline{B}$ is an internal block, and it is not weak: $(A,x)$ is not an apex caterpillar, and neither is the member of $\Ccal_{G}(z)$ that contains $x$, rooted at $z$, because it contains $\overline{B}_{1}$ (\autoref{lem:member_with_bulb}).
Then $z$ is a pole of $G$ that belongs to $A$, a contradiction.

Let $t\in V(\overline{B})\setminus\{x\}$. The member of $\Ccal_{G}(t)$ that contains $x$ contains $\overline{B}_{1}$, so, rooted at $t$, it is not an apex caterpillar (\autoref{lem:member_with_bulb}). The other members of $\Ccal_{G}(t)$ are the graphs of the $t$-flaps of $\overline{B}$, which are apex caterpillars. So the graph of the $t$-stem of $G$ is the union of the graphs of the $t$-flaps of $\overline{B}$ (or the graph with the single vertex $t$), and $A$ is the union of this graph and of
\[B_{t}=\overline{B}\cup\cupall\{{F}_{G}(\overline{B},z)\mid z\in V(\overline{B})\setminus\{x,t\}\}.\]
It remains to find $t$ such that $(B_{t},x,t)$ is an abstract bulb.

If $\overline{B}$ is a bridge with endpoints $x$ and $t$, then $B_{t}=\overline{B}$, and $(B_{t},x,t)$ is a bulb of the $(x,t)$-enhancement of the graph $\overline{B}$, and this enhancement belongs to $\Dcal$.

Suppose now that $\overline{B}$ is not a bridge. As $y$ is an extreme of $\overline{B}_{1}$, the 1-graph $({F}_{G}(\overline{B}_{1},y),y)$ contains as a rooted minor a graph $R$ of the set
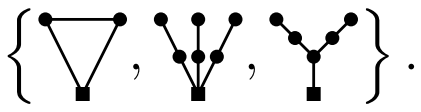
\[\left\{\dispgc{.6}{rroot1},\dispgc{.6}{rroot2},\dispgc{.6}{rroot3}\right\}.\]
Let $G'$ be the graph obtained from $A\cup B_{1}$ by identifying $y$ with the root of a copy of $R$ and, if $\overline{B}_{1}$ is a bridge, by adding a new vertex $s$ adjacent to $x$ and $y$. Let $Q$ be the block of $G'$ that contains $x$ and $y$; so $Q=\overline{B}_{1}$, or $Q$ is the triangle $xys$.
If $\overline{B}_{1}$ is 2-connected, then $G'$ is a minor of $G$, so $G'\in\Ccal$.
Suppose that $\overline{B}_{1}$ is a bridge. We show that $G'\in\Ccal$ with \autoref{lem:root_first_set}, which is in the next subsection and whose proof does not use the results of this subsection.
Let $F={F}_{G}(\overline{B},x)$. As $A$ is the member of $\Ccal_{G}(x)$ that contains $\overline{B}$, we have $G=F\cup A$ and $V(F)\cap V(A)=\{x\}$. By \autoref{obs:non_apex_member}, the vertex $x$ is an extreme of $\overline{B}$, because the member of $\Ccal_{G}(x)$ that contains $\overline{B}_{1}$ is an $x$-flap of $\overline{B}$ that is not an apex caterpillar (\autoref{lem:member_with_bulb}); so $(F,x)$ contains a graph of the set above as a rooted minor. The graph $A-x$ is connected, and $x$ has at least two neighbors in the 2-connected graph $\overline{B}$. So, by \autoref{lem:root_first_set}, $A$ has a path decomposition of width at most two whose first set contains $x$; let $\mathcal{X}$ be its reverse.
The graph $R-y$ is a forest of caterpillars, so it has a path decomposition of width at most one (\autoref{lem:pw1_caterpillars}), and, by adding $y$ to all its sets, we obtain a path decomposition $\mathcal{Y}$ of $R$ of width at most two.
The graph $G'$ is the union of $A$, of the triangle $xys$, and of $R$; the only vertex of the triangle in $A$ is $x$, its only vertex in $R$ is $y$, and $A$ and $R$ are disjoint. So $\mathcal{X}$, followed by the set $\{x,y,s\}$ and by $\mathcal{Y}$, is a path decomposition of $G'$ of width at most two. Hence $G'\in\Ccal$.
In $G'$, the flaps of $\overline{B}$ that do not contain $Q$ are its $z$-flaps with $z\neq x$, which are apex caterpillars.
The flaps of $Q$ that do not contain $\overline{B}$ are the $y$-flaps, which come from $R$ and are apex caterpillars, and, if $Q=\overline{B}_{1}$, the $z$-flaps with $z\in V(\overline{B}_{1})\setminus\{x,y\}$, which are apex caterpillars by \autoref{obs:non_apex_member}, as $z$ is not an extreme of $\overline{B}_{1}$ in $G$.
By \autoref{lem:enhancement_two_blocks}, there are $t\in V(\overline{B})\setminus\{x\}$ and $t'\in V(Q)\setminus\{x\}$ such that the $(t,t')$-enhancement $G^{*}$ of $G'$ belongs to $\Dcal$ and $\overline{B}$ is the block of a bulb of $G^{*}$ with poles $t$ and $x$.
As ${F}_{G^{*}}(\overline{B},z)={F}_{G}(\overline{B},z)$ for $z\in V(\overline{B})\setminus\{x,t\}$, this bulb is $(B_{t},x,t)$, which is therefore an abstract bulb.
\end{proof}

If, for every non-trivial extremal attachment $\mathbf{A}=(A,x)$ of a graph $G\in\Dcal$, we choose a factorization vertex $t$ and an abstract bulb $\mathbf{B}=(B,x,t)$ as in the definition, then the map that sends $\mathbf{A}$ to the pair formed by $\mathbf{B}$ and the $t$-stem of $G$ is injective, because $A$ is the union of $B$ and of the graph of the $t$-stem of $G$.

\subsection{Gluing ends, bulbs, and stems}\label{sec:gluing}

In this subsection we prove that ends, bulbs, and stems can be glued (\autoref{lem:gluing}), and we deduce a structure theorem for the graphs of $\Dcal$ (\autoref{th:structure}).
For the gluing, we use the following \emph{boundary property}: every abstract bulb $(B,p,q)$ has a path decomposition of width at most two whose first set contains $p$ and whose last set contains $q$, and every abstract end $(E,p)$ has a path decomposition of width at most two whose last set contains $p$.
We prove it in \autoref{lem:boundary_property}; the proof uses \autoref{lem:root_first_set} and \autoref{lem:factorization_point}.

Let $p$ be a cut vertex of a graph $H\in\Gcal$, with $H=F\cup K$ and $V(F)\cap V(K)=\{p\}$. The next lemma shows that, if $(F,p)$ contains one of the three rooted graphs of the definition of extremes, $K-p$ is connected, and $p$ has at least two neighbors in $K$, then $K$ has a path decomposition of width at most two whose first set contains $p$.

\begin{lemma}
\label{lem:root_first_set}
Let $H$ be a graph with $\pw(H)\leq 2$, and let $F$ and $K$ be subgraphs of $H$ such that $H=F\cup K$ and $V(F)\cap V(K)=\{p\}$.
Suppose that the 1-graph $(F,p)$ contains one of the graphs in the set
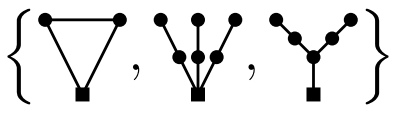
\[\left\{\dispgc{.6}{rroot1},\dispgc{.6}{rroot2},\dispgc{.6}{rroot3}\right\}\]
as a rooted minor, that $K-p$ is connected, and that $p$ has at least two neighbors in $K$.
Then $K$ has a path decomposition of width at most two whose first set contains $p$.
\end{lemma}

\begin{proof}
Let $(R,p)$ be a graph of this set that is a rooted minor of $(F,p)$, with $V(R)\cap V(K)=\{p\}$.
By the compatibility of rooted minors with gluing at the roots (\autoref{sec:basic_concepts}), $R\cup K$ is a minor of $H$. As $\Gcal$ is closed under taking minors (\autoref{prop:pw2_obstructions}), $\pw(R\cup K)\leq 2$.
Let $\langle X_{1},\ldots,X_{m}\rangle$ be a path decomposition of $R\cup K$ of width at most two.
For a subgraph $S$ of $R\cup K$, let $I_{S}$ be the set of the indices $i$ such that $X_{i}$ contains a vertex of $S$.
If $S$ is connected, then $I_{S}$ is a set of consecutive integers, because so is $I_{v}$ for every vertex $v$, and every edge of $S$ is contained in some $X_{i}$.
Let $I_{p}=[s,t]$.

If $|X_{i}\cap V(K)|\leq 2$ for every $i<s$, then the sets $(X_{i}\cap V(K))\cup\{p\}$, $i<s$, followed by the sets $X_{i}\cap V(K)$, $i\geq s$, form a path decomposition of $K$ of width at most two whose first set contains $p$.
If $|X_{i}\cap V(K)|\leq 2$ for every $i>t$, we add $p$ in the same way to the sets $X_{i}\cap V(K)$, $i>t$, and we reverse the sequence.
It remains to show that there are no indices $k_{1}<s$ and $k_{2}>t$ such that $|X_{k_{1}}\cap V(K)|=|X_{k_{2}}\cap V(K)|=3$.
Suppose that such indices exist. Then $X_{k_{1}}$ and $X_{k_{2}}$ are subsets of $V(K)\setminus\{p\}$, so they contain no vertex of $R$. We use the following facts.
\begin{enumerate}[label=(\alph*)]
\item For every $i\in[k_{1},k_{2}]$, $X_{i}$ contains a vertex of $K-p$, because $K-p$ is connected and $k_{1},k_{2}\in I_{K-p}$.
\item For every connected component $C$ of $R-p$, $I_{C}\subseteq[k_{1}+1,k_{2}-1]$: $C$ contains a neighbor of $p$, so $I_{C}$ meets $[s,t]$, and $k_{1},k_{2}\notin I_{C}$.
\item For every $i\in[s,t]$, $X_{i}$ contains $p$ and, by (a), a vertex of $K-p$, so it contains at most one vertex of $R-p$.
Every set $X_{i}$ that contains two adjacent vertices of $R-p$ consists of these two vertices and, by (a) and (b), of a vertex of $K-p$; so $p\notin X_{i}$ and $i\notin[s,t]$.
\end{enumerate}

If $R$ is the first graph of the set, then $R-p$ consists of two adjacent vertices $y$ and $z$, both adjacent to $p$, and a set that contains the triangle $pyz$ contradicts (c).

If $R$ is the second graph, then $R-p$ consists of three edges $a_{j}b_{j}$, $j\in[3]$, where $a_{j}$ is adjacent to $p$.
For $j\in[3]$, let $X_{h_{j}}$ be a set that contains $a_{j}$ and $b_{j}$; by (c), $h_{j}\notin[s,t]$.
So two of $h_{1},h_{2},h_{3}$ are on the same side of $[s,t]$; reversing the sequence if necessary, we may assume that $h_{1},h_{2}<s$.
For $j\in[2]$, $I_{a_{j}}$ contains $h_{j}<s$ and the index of a set that contains $a_{j}$ and $p$, which is at least $s$; so $s\in I_{a_{j}}$.
Then $X_{s}$ contains $a_{1}$ and $a_{2}$, contrary to (c).

If $R$ is the third graph, then $R-p$ is a path $b_{2}a_{2}ca_{3}b_{3}$, where $c$ is adjacent to $p$.
For $j\in\{2,3\}$, let $X_{i_{j}}$ be a set that contains $c$ and $a_{j}$, and let $X_{h_{j}}$ be a set that contains $a_{j}$ and $b_{j}$.
By (c), $i_{j}\notin[s,t]$, and $c\notin X_{h_{j}}$, that is, $h_{j}\notin I_{c}$.
Let $X_{\ell}$ be a set that contains $p$ and $c$; so $\ell\in[s,t]\cap I_{c}$.
\begin{itemize}
\item Suppose that $i_{2}$ and $i_{3}$ are on the same side of $[s,t]$; reversing the sequence if necessary, we may assume that $i_{2},i_{3}<s$.
Let $\ell_{0}=\min I_{c}$; so $\ell_{0}\leq i_{j}<s\leq\ell$ and $[\ell_{0},\ell]\subseteq I_{c}$.
Let $j\in\{2,3\}$. If $h_{j}>\ell$, then $\ell\in I_{a_{j}}$, because $i_{j}<\ell<h_{j}$, and $X_{\ell}$ contains $a_{j}$ and $c$, contrary to (c).
So $h_{j}<\ell$ and, as $h_{j}\notin I_{c}$, $h_{j}<\ell_{0}$. Hence $\ell_{0}\in I_{a_{j}}$, because $h_{j}<\ell_{0}\leq i_{j}$.
Then $X_{\ell_{0}}$ contains $c$, $a_{2}$, $a_{3}$ and, by (a) and (b), a vertex of $K-p$, a contradiction.
\item Suppose that $i_{2}<s$ and $i_{3}>t$; the case $i_{2}>t$ and $i_{3}<s$ is symmetric.
Then $[s,t]\subseteq I_{c}$, so, for every $i\in[s,t]$, $X_{i}$ consists of $p$, $c$, and, by (a), one vertex $w_{i}$ of $K-p$.
Let $i\in[s,t-1]$, and suppose that $w_{i}\neq w_{i+1}$. Then no vertex of $K-p$ belongs to both $X_{i}$ and $X_{i+1}$. So every vertex of $K-p$ belongs only to sets with index at most $i$, or only to sets with index at least $i+1$, and no edge joins two vertices of these two kinds. The vertices of $X_{k_{1}}$ are of the first kind and those of $X_{k_{2}}$ are of the second kind, so $K-p$ is not connected, a contradiction.
Hence $w_{s}=w_{s+1}=\cdots=w_{t}$. Every neighbor of $p$ in $K$ belongs to a set $X_{i}$ with $i\in[s,t]$, so it is $w_{s}$. This contradicts the assumption that $p$ has at least two neighbors in $K$.\qedhere
\end{itemize}
\end{proof}

The next lemma is the boundary property stated at the beginning of this subsection.
For bulbs, it follows from \autoref{lem:root_first_set}, applied at each of the two poles; for ends, the proof also uses \autoref{lem:factorization_point}.

\begin{lemma}
\label{lem:boundary_property}
Every abstract bulb $(B,p,q)$ has a path decomposition of width at most two whose first set contains $p$ and whose last set contains $q$.
Every abstract end $(E,p)$ has a path decomposition of width at most two whose last set contains $p$.
\end{lemma}

\begin{proof}
Let $(B,p,q)$ be a bulb of a graph $G\in\Dcal$, and let $\overline{B}$ be its block.
If $\overline{B}$ is a bridge, then $B=\overline{B}$, and $\langle\{p,q\}\rangle$ is a path decomposition as required.
Suppose that $\overline{B}$ is 2-connected, and let $L={F}_{G}(\overline{B},p)$ and $R={F}_{G}(\overline{B},q)$.
Then $G=L\cup B\cup R$, $V(L)\cap V(B)=\{p\}$, $V(R)\cap V(B)=\{q\}$, and $V(L)\cap V(R)=\emptyset$.
As $p$ and $q$ are extremes of $\overline{B}$, the 1-graphs $(L,p)$ and $(R,q)$ contain one of the graphs in the set of \autoref{lem:root_first_set} as a rooted minor.
The graph $B-p$ is connected, because $\overline{B}-p$ is connected and every other vertex of $B$ belongs to a connected graph ${F}_{G}(\overline{B},z)$ with $z\in V(\overline{B})\setminus\{p,q\}$; in the same way, $B-q$ is connected.
As $\overline{B}$ is 2-connected, each of $p$ and $q$ has at least two neighbors in $\overline{B}$.

By \autoref{lem:root_first_set}, applied to $G$ with $F=L$ and $K=B\cup R$ (the graph $K-p$ is connected, as $q\in V(B-p)$), $B\cup R$ has a path decomposition of width at most two whose first set contains $p$.
Let $T_{p}$ be a triangle $pyz$, where $y$ and $z$ are new vertices. Adding the set $\{p,y,z\}$ at the beginning of this path decomposition, we obtain a path decomposition of $H_{1}=T_{p}\cup B\cup R$ of width at most two.
By \autoref{lem:root_first_set}, applied to $H_{1}$ with $F=R$, $K=T_{p}\cup B$, and $q$ in the role of $p$ (the graph $K-q$ is connected, as $p\in V(B-q)$), $T_{p}\cup B$ has a path decomposition $\langle Z_{1},\ldots,Z_{r}\rangle$ of width at most two whose first set contains $q$.
Some set $Z_{i}$ contains the triangle $pyz$, so $Z_{i}=\{p,y,z\}$ and $Z_{i}\cap V(B)=\{p\}$.
As $B-p$ is connected and has no vertex in $Z_{i}$, its vertices belong only to sets with index smaller than $i$, or only to sets with index larger than $i$; as $q\in Z_{1}$, the first case holds.
So every edge of $B$ is contained in a set $Z_{l}$ with $l<i$, and $\langle Z_{1}\cap V(B),\ldots,Z_{i}\cap V(B)\rangle$ is a path decomposition of $B$ of width at most two whose first set contains $q$ and whose last set is $\{p\}$. Its reverse is as required.

Now let $(E,p)$ be the end of a graph $G\in\Dcal$ at an extremal pole $p$, let $(T,p)$ be the $p$-stem of $G$, and let $(A,p)$ be the extremal attachment of $G$ at $p$; so $E=T\cup A$ and $V(T)\cap V(A)=\{p\}$.
For every abstract stem $(T',t)$, the graph $T'-t$ is a forest of caterpillars, so it has a path decomposition of width at most one (\autoref{lem:pw1_caterpillars}); adding $t$ to all its sets, or taking $\langle\{t\}\rangle$ if $t$ is the only vertex of $T'$, gives a path decomposition of $T'$ of width at most two all of whose sets contain $t$.
Let $\mathcal{T}$ be such a path decomposition of $T$.
If $(A,p)$ is trivial, then $E=T$, and $\mathcal{T}$ is as required.
Otherwise, by \autoref{lem:factorization_point}, there are a vertex $t\in V(A)\setminus\{p\}$ and an abstract bulb $(B,p,t)$ such that $A=B\cup T'$, where $(T',t)$ is the $t$-stem of $G$.
The graph $B-t$ is connected: $(B,p,t)$ is a bulb of some graph of $\Dcal$, and if its block is 2-connected, the argument of the first part applies in that graph; otherwise $B-t$ is the single vertex $p$. As $B-t$ contains $p$, it is contained in the member of $\Ccal_{G}(t)$ that contains $p$. This member contains the block of the bulb of $G$ with pole $p$, so, rooted at $t$, it is not an apex caterpillar (\autoref{lem:member_with_bulb}), and it is not one of the members of $\Ccal_{G}(t)$ whose union is $T'$.
Hence $V(B)\cap V(T')=\{t\}$; and $V(T')\cap V(T)=\emptyset$, because $T'\subseteq A$ and $p\notin V(T')$.
Let $\mathcal{T}'$ be a path decomposition of $T'$ of width at most two all of whose sets contain $t$, and let $\mathcal{Q}$ be the reverse of a path decomposition of $B$ given by the first part; so the first set of $\mathcal{Q}$ contains $t$ and its last set contains $p$.
Then $\mathcal{T}'$, followed by $\mathcal{Q}$ and by $\mathcal{T}$, is a path decomposition of $E$ of width at most two whose last set contains $p$: the only vertices that belong to two of the graphs $T'$, $B$, $T$ are $t$, which belongs to $T'$ and $B$, and $p$, which belongs to $B$ and $T$, and the sets of this sequence that contain $t$ (resp.\ $p$) have consecutive indices.
\end{proof}

The next lemma gives conditions under which a union of abstract ends, abstract bulbs, and abstract stems belongs to $\Ccal^{(k)}$, and it identifies the bulbs, the stems, and the ends of this union.

\begin{lemma}
\label{lem:gluing}
Let $k\geq 1$, let $(B_{i},p_{i},p_{i+1})$, $i\in[k]$, be abstract bulbs, let $(T_{i},p_{i})$, $2\leq i\leq k$, be abstract stems, and let $(E_{1},p_{1})$ and $(E_{k+1},p_{k+1})$ be abstract ends. Suppose that the vertices $p_{1},\ldots,p_{k+1}$ are pairwise distinct, that every vertex that belongs to two of these graphs is a root of both of them, and that, for $j\in\{1,k+1\}$, $E_{j}$ is not a caterpillar if the block of the abstract bulb with pole $p_{j}$ is a bridge. Then the union $G$ of these graphs belongs to $\Ccal^{(k)}$. The bulbs of $G$ are $(B_{i},p_{i},p_{i+1})$, $i\in[k]$, its stems at the internal poles are $(T_{i},p_{i})$, $2\leq i\leq k$, and its ends are $(E_{1},p_{1})$ and $(E_{k+1},p_{k+1})$.
\end{lemma}

\begin{proof}
For $i\in[k]$, let $\overline{B}_{i}$ be the block of $(B_{i},p_{i},p_{i+1})$.

\emph{Pathwidth.} By \autoref{lem:boundary_property}, $E_{1}$ has a path decomposition of width at most two whose last set contains $p_{1}$, $E_{k+1}$ has one whose first set contains $p_{k+1}$ (the reverse of the one given by the boundary property), and, for $i\in[k]$, $B_{i}$ has one whose first set contains $p_{i}$ and whose last set contains $p_{i+1}$. For $2\leq i\leq k$, $T_{i}-p_{i}$ has a path decomposition of width at most one (\autoref{lem:pw1_caterpillars}), and we add $p_{i}$ to each of its sets. The concatenation of the path decompositions of $E_{1},B_{1},T_{2},B_{2},\ldots,T_{k},B_{k},E_{k+1}$, in this order, is a path decomposition of $G$ of width at most two: only the vertices $p_{1},\ldots,p_{k+1}$ belong to two of these graphs, and, for each of them, the sets that contain it are consecutive. As $G$ is connected, $G\in\Ccal$.

\emph{The blocks $\overline{B}_{i}$.} Let $i\in[k]$ and $j\in\{i,i+1\}$. If $j\in\{1,k+1\}$, then ${F}_{G}(\overline{B}_{i},p_{j})=E_{j}$; so $({F}_{G}(\overline{B}_{i},p_{j}),p_{j})$ contains one of the graphs in the set of \autoref{lem:root_first_set} as a rooted minor, and ${F}_{G}(\overline{B}_{i},p_{j})$ is not a caterpillar if $\overline{B}_{i}$ is a bridge. Otherwise, ${F}_{G}(\overline{B}_{i},p_{j})$ contains the blocks $\overline{B}_{l}$ that follow $\overline{B}_{i}$ on the side of $p_{j}$ and the end on this side; one of these blocks is 2-connected, or the last of them is a bridge and the end is not a caterpillar, so ${F}_{G}(\overline{B}_{i},p_{j})$ is not a caterpillar. By \autoref{obs:non_apex_member}, $p_{i}$ and $p_{i+1}$ are extremes of $\overline{B}_{i}$.
For every other vertex $z$ of $\overline{B}_{i}$, ${F}_{G}(\overline{B}_{i},z)$ is contained in $B_{i}$, and it is the same as in a graph of $\Dcal$ of which $(B_{i},p_{i},p_{i+1})$ is a bulb, so $z$ is not an extreme of $\overline{B}_{i}$. So $\overline{B}_{i}$ is an internal block of $G$ with extremes $p_{i}$ and $p_{i+1}$. It is not weak: if it is not a bridge, by \autoref{lem:weak_block_bridge}; if it is a bridge, because the member of $\Ccal_{G}(p_{i})$ that contains $p_{i+1}$, minus $p_{i}$, is ${F}_{G}(\overline{B}_{i},p_{i+1})$, the member of $\Ccal_{G}(p_{i+1})$ that contains $p_{i}$, minus $p_{i+1}$, is ${F}_{G}(\overline{B}_{i},p_{i})$, and these graphs are not caterpillars. As the $(p_{i},p_{i+1})$-extension of $\overline{B}_{i}$ is $B_{i}$, $(B_{i},p_{i},p_{i+1})$ is a bulb of $G$.

\emph{The other blocks.} Let $Z$ be another block of $G$.
Suppose first that $Z$ lies in a stem $T_{i}$, or in a member of $\Ccal_{G}(z)$ that is contained in some $B_{i}$ and meets $\overline{B}_{i}$ only in a vertex $z$ that is not a pole. Then $Z$ lies in a member $M$ of $\Ccal_{G}(x_{0})$, for a vertex $x_{0}$ of some $\overline{B}_{i}$, such that $M-x_{0}$ is a caterpillar: for a stem by definition, and in the other case by \autoref{obs:non_apex_member}, as $z$ is not an extreme of $\overline{B}_{i}$. Let $x$ be the vertex of $Z$ that separates $Z-x$ from $x_{0}$ (possibly $x=x_{0}$). The vertex $x$ is an extreme of $Z$, because ${F}_{G}(Z,x)$ contains the block of a bulb, so it is not a caterpillar (\autoref{lem:member_with_bulb}). If $Z$ is internal, its extremes are $x$ and another vertex $y$, and the member of $\Ccal_{G}(x)$ that contains $y$, minus $x$, is a connected subgraph of the caterpillar $M-x_{0}$, hence a caterpillar; so $Z$ is weak.
Suppose now that $Z$ lies in an end $E_{j}$, and let $H\in\Dcal$ be a graph of which $(E_{j},p_{j})$ is an end. For every vertex $y$ of $Z$, a member of $\Ccal_{G}(y)$ is either contained in $E_{j}$, and then it is also a member of $\Ccal_{H}(y)$, or it contains the block of a bulb of $G$, and then the member of $\Ccal_{H}(y)$ that is not contained in $E_{j}$ contains the block of a bulb of $H$. In the second case, by \autoref{lem:member_with_bulb} and \autoref{obs:non_apex_member}, neither of the two members, rooted at $y$, is an apex caterpillar, and both contain one of the graphs in the set of \autoref{lem:root_first_set} as a rooted minor. Hence $Z$ is an internal and non-weak block of $G$ if and only if $Z$ is an internal and non-weak block of $H$. As $E_{j}$ contains no pole of $H$ other than $p_{j}$ (by \autoref{lem:bulbs_sequence}, as in the proof of \autoref{lem:attachments_form_stem}), $Z$ is not the block of a bulb of $H$, so it is not the block of a bulb of $G$.

Therefore the bulbs of $G$ are $(B_{i},p_{i},p_{i+1})$, $i\in[k]$, and $G\in\Ccal^{(k)}$; its extremal poles are $p_{1}$ and $p_{k+1}$. For $2\leq i\leq k$, the members of $\Ccal_{G}(p_{i})$ other than the two that contain $\overline{B}_{i-1}$ and $\overline{B}_{i}$ are those of $T_{i}$, which are apex caterpillars, while these two are not (\autoref{lem:member_with_bulb}); so $(T_{i},p_{i})$ is the $p_{i}$-stem of $G$. Finally, ${F}_{G}(\overline{B}_{1},p_{1})=E_{1}$ and ${F}_{G}(\overline{B}_{k},p_{k+1})=E_{k+1}$, so these are the ends of $G$.
\end{proof}

In the rest of the paper, a \emph{sequence of pieces as in \autoref{lem:gluing}} is a sequence $(E_{1},B_{1},T_{2},B_{2},\ldots,\allowbreak T_{k},B_{k},E_{k+1})$, with $k\geq1$, where the 1-graphs $(E_{1},p_{1})$ and $(E_{k+1},p_{k+1})$, the 2-graphs $(B_{i},p_{i},p_{i+1})$, $i\in[k]$, and the 1-graphs $(T_{i},p_{i})$, $2\leq i\leq k$, satisfy the hypotheses of \autoref{lem:gluing}; in the sequence, $E_{1}$ stands for $(E_{1},p_{1})$, $B_{i}$ for $(B_{i},p_{i},p_{i+1})$, and so on.
Its \emph{reverse} is the sequence $(E_{k+1},B_{k}',T_{k},\ldots,T_{2},B_{1}',E_{1})$, where $B_{i}'$ stands for the abstract bulb $(B_{i},p_{i+1},p_{i})$; it is a sequence of pieces as in \autoref{lem:gluing}, with the poles in the reverse order.
A sequence and its reverse are different, because the roots $p_{1}$ and $p_{k+1}$ of their first terms are different.
With \autoref{lem:bulbs_sequence}, \autoref{lem:gluing} gives the following structure theorem.
It shows that every graph of $\Ccal^{(k)}$ is the union of the graphs of exactly two sequences of pieces as in \autoref{lem:gluing}, one the reverse of the other; the enumeration of the graphs of $\Dcal$ is based on this theorem.

\begin{theorem}\label{th:structure}
Let $k\geq1$, and let $G$ be a graph.
\begin{enumerate}[label=(\roman*)]
\item The graph $G$ belongs to $\Ccal^{(k)}$ if and only if it is the union of the graphs of a sequence $(E_{1},B_{1},T_{2},\allowbreak B_{2},\ldots,\allowbreak T_{k},B_{k},E_{k+1})$ of pieces as in \autoref{lem:gluing}.
\item If $G\in\Ccal^{(k)}$, then there are exactly two sequences of pieces as in \autoref{lem:gluing} such that $G$ is the union of their graphs, and each of them is the reverse of the other. In each of them, the bulbs of $G$ are $(B_{i},p_{i},p_{i+1})$, $i\in[k]$, the stems of $G$ at its internal poles are $(T_{i},p_{i})$, $2\leq i\leq k$, and the ends of $G$ are $(E_{1},p_{1})$ and $(E_{k+1},p_{k+1})$.
\item If $G\in\Ccal^{(k)}$ and $p$ is an extremal pole of $G$, then the end of $G$ at $p$ is the union of the graphs of the $p$-stem of $G$ and of the extremal attachment ${\bf A}=(A,p)$ of $G$ at $p$. If ${\bf A}$ is not trivial, then there are a vertex $t\in V(A)\setminus\{p\}$ and an abstract bulb $(B,p,t)$ such that $A$ is the union of $B$ and of the graph of the $t$-stem of $G$.
\end{enumerate}
\end{theorem}

\begin{proof}
(i) Suppose that $G\in\Ccal^{(k)}$, and let $\langle{\bf B}_{1},\ldots,{\bf B}_{k}\rangle$ and $\langle p_{1},\ldots,p_{k+1}\rangle$ be orderings of the bulbs and of the poles of $G$ as in \autoref{lem:bulbs_sequence}, where ${\bf B}_{i}=(B_{i},p_{i},p_{i+1})$.
For $i\in[k+1]$, let $(T_{i},p_{i})$ be the $p_{i}$-stem of $G$. For $j\in\{1,k+1\}$, let $(A_{j},p_{j})$ be the extremal attachment and $(E_{j},p_{j})$ the end of $G$ at $p_{j}$; then $E_{j}=T_{j}\cup A_{j}$ (see the definition of ends in \autoref{sec:decomposing_graphs}).
By \autoref{sec:decomposing_graphs}, $G$ is the union of the graphs $B_{1},\ldots,B_{k}$, $T_{1},\ldots,T_{k+1}$, $A_{1}$ and $A_{k+1}$, and every vertex that belongs to two of these graphs is a pole of $G$ that is a root of both.
As $E_{j}=T_{j}\cup A_{j}$ for $j\in\{1,k+1\}$, $G$ is the union of the graphs of the sequence $(E_{1},B_{1},T_{2},B_{2},\ldots,T_{k},B_{k},E_{k+1})$, and every vertex that belongs to two graphs of this sequence is a root of both.
As $G\in\Dcal$, the 1-graphs $(E_{1},p_{1})$ and $(E_{k+1},p_{k+1})$ are abstract ends, the 2-graphs ${\bf B}_{i}$ are abstract bulbs, and the 1-graphs $(T_{i},p_{i})$ are abstract stems.
The poles $p_{1},\ldots,p_{k+1}$ are pairwise distinct, and, for $j\in\{1,k+1\}$, if the block of the bulb of $G$ with pole $p_{j}$ is a bridge, then $E_{j}$ is not a caterpillar (see the definition of ends).
So this sequence is a sequence of pieces as in \autoref{lem:gluing}.
The converse is \autoref{lem:gluing}.

(ii) Let $G\in\Ccal^{(k)}$, and let $(\hat{E}_{1},\hat{B}_{1},\hat{T}_{2},\hat{B}_{2},\ldots,\hat{T}_{k'},\hat{B}_{k'},\hat{E}_{k'+1})$ be a sequence of pieces as in \autoref{lem:gluing}, with poles $q_{1},\ldots,q_{k'+1}$, such that $G$ is the union of its graphs.
By \autoref{lem:gluing}, the bulbs of $G$ are $(\hat{B}_{i},q_{i},q_{i+1})$, $i\in[k']$, its stems at the internal poles are $(\hat{T}_{i},q_{i})$, $2\leq i\leq k'$, and its ends are $(\hat{E}_{1},q_{1})$ and $(\hat{E}_{k'+1},q_{k'+1})$. This gives the second sentence of (ii), and $k'=k$.
The poles of $G$ are the poles of its bulbs, that is, the pairwise distinct vertices $q_{1},\ldots,q_{k+1}$. So, for $i\in[k-1]$, the only bulbs of $G$ that have $q_{i+1}$ as a pole are $(\hat{B}_{i},q_{i},q_{i+1})$ and $(\hat{B}_{i+1},q_{i+1},q_{i+2})$.
Hence the orderings $\langle(\hat{B}_{1},q_{1},q_{2}),\ldots,(\hat{B}_{k},q_{k},q_{k+1})\rangle$ and $\langle q_{1},\ldots,q_{k+1}\rangle$ satisfy the conditions of \autoref{lem:bulbs_sequence}, and, by the uniqueness in this lemma, $\langle q_{1},\ldots,q_{k+1}\rangle$ is the ordering $\langle p_{1},\ldots,p_{k+1}\rangle$ of (i) or its reverse.
In the first case, $(\hat{B}_{i},q_{i},q_{i+1})$ is the bulb of $G$ with poles $p_{i}$ and $p_{i+1}$, so $\hat{B}_{i}=B_{i}$; as the stems and the ends of $G$ at its poles are determined by $G$, we also have $\hat{T}_{i}=T_{i}$ and $\hat{E}_{j}=E_{j}$, and the sequence is the sequence of (i). In the second case, in the same way, the sequence is the reverse of the sequence of (i).
These two sequences are different, as noted before the theorem.

(iii) The first sentence is shown after the definition of ends in \autoref{sec:decomposing_graphs}. The second sentence is \autoref{lem:factorization_point}, by the definition of factorization vertices.
\end{proof}

We use \autoref{th:structure} to count the graphs of $\Dcal$ in \autoref{lem:gf_equalities} and in \autoref{lem:unlabelled_gf_equalities}.

\subsection{Connected graphs without bulbs}\label{sec:graphs_without_bulbs}

So far we have defined the classes of graphs $\Gcal$, $\Ccal$, $\Ccal^{(k)}$, $\Dcal$, the class of 1-graphs $\dot{\Scal}$, and the classes of 2-graphs $\ddot{\Ccal}^{(k)}$ and $\ddot{\Dcal}$.
If $\Xcal\in\{\dot{\Scal},\Gcal,\Ccal,\Ccal^{(k)},\Dcal,\ddot{\Ccal}^{(k)},\ddot{\Dcal}\}$, we define $\Xcal_{n}$ as the set of the elements of $\Xcal$ whose vertex set is $[n]$; when we consider unlabeled graphs, $\Xcal_{n}$ is the set of the isomorphism classes of the elements of $\Xcal$ with $n$ vertices.
The next lemma bounds the number of connected graphs of $\Gcal$ without bulbs by the numbers of abstract stems and of graphs of $\Ccal$ with one or two bulbs and six more vertices; the proof uses enhancements.
It is used in \autoref{lem:graphs_without_bulbs_negligible} and \autoref{lem:unlabelled_graphs_without_bulbs_negligible} to show that the connected graphs without bulbs are negligible.

\begin{lemma}
\label{lem:bound_c0}
For every $n\geq 2$, $|\Ccal^{(0)}_{n}|\leq |\dot{\Scal}_{n}|+|\Ccal^{(1)}_{n+6}|+|\Ccal^{(2)}_{n+6}|$.
The same holds when we consider unlabeled graphs.
\end{lemma}

\begin{proof}
We show that there is an injection $\frak{h}\colon\Ccal^{(0)}_{n}\to\dot{\Scal}_{n}\cup\Ccal^{(1)}_{n+6}\cup\Ccal^{(2)}_{n+6}$.
Let $G\in\Ccal^{(0)}_{n}$. For a vertex $x$ of $G$, we say that a member $M$ of $\Ccal_{G}(x)$ is \emph{heavy} if $(M,x)$ is not an apex caterpillar, that is, if $M-x$ is not a caterpillar. We first show the following.
\begin{itemize}
\item[$(\ast)$] No block $Z$ of $G$ has two distinct vertices $z_{1}$ and $z_{2}$ such that, for $i\in[2]$, some $z_{i}$-flap of $Z$ is heavy.
\end{itemize}
Suppose otherwise, and let $M_{i}$ be a heavy $z_{i}$-flap of $Z$, $i\in[2]$. By \autoref{obs:non_apex_member}, $z_{1}$ and $z_{2}$ are extremes of $Z$, so $Z$ is an internal block with extremes $z_{1}$ and $z_{2}$ (\autoref{lem:block_two_poles}). For $i\in[2]$, the member of $\Ccal_{G}(z_{i})$ that contains $z_{3-i}$ contains $M_{3-i}$; after removing $z_{i}$, this member contains the connected graph $M_{3-i}-z_{3-i}$, which is not a caterpillar, so it is not a caterpillar either. Hence $Z$ is not weak, and $Z$ is the block of a bulb of $G$, a contradiction.

If, for some vertex $a$ of $G$, no member of $\Ccal_{G}(a)$ is heavy, then $G-a$ is a forest of caterpillars, so $(G,a)\in\dot{\Scal}_{n}$, and we set $\frak{h}(G)=(G,a)$, where $a$ is the smallest such vertex.
Otherwise, let $M$ be a heavy member of $\Ccal_{G}(x)$, for some vertex $x$, with the minimum number of vertices. If there are several choices, we fix one by a rule that depends only on $G$, for instance the lexicographically smallest pair $(x,V(M))$; the same applies to the choice of the vertices $a_{1}$ and $a_{2}$ below. Let $Z$ be the block of $M$ that contains $x$; it is unique, because $M-x$ is connected. For $z\in V(Z)\setminus\{x\}$, every $z$-flap of $Z$ has fewer vertices than $M$, so it is not heavy.

\medskip
\noindent\emph{Case 1: $M$ is the only heavy member of $\Ccal_{G}(x)$.} Then all flaps of $Z$ are apex caterpillars.
Suppose that $Z$ is a bridge, with endpoints $x$ and $y$. As some member of $\Ccal_{G}(y)$ is heavy and the $y$-flaps of $Z$ are not, the member $N$ of $\Ccal_{G}(y)$ that contains $x$ is heavy. So ${F}_{G}(Z,x)=N-y$ and ${F}_{G}(Z,y)=M-x$ are not caterpillars. By \autoref{obs:non_apex_member}, $x$ and $y$ are extremes of $Z$, and $Z$ is not weak, so $Z$ is the block of a bulb of $G$, a contradiction.
So $Z$ is not a bridge and, by \autoref{lem:enhancement_one_block}, there are two vertices $a_{1}$ and $a_{2}$ of $Z$ such that the $(a_{1},a_{2})$-enhancement $G^{*}$ of $G$ belongs to $\Dcal$, and $Z$ is the block of its unique bulb. We set $\frak{h}(G)=G^{*}\in\Ccal^{(1)}_{n+6}$.

\medskip
\noindent\emph{Case 2: $\Ccal_{G}(x)$ has another heavy member $M'$.} By \autoref{lem:two_non_apex_members}, $M$ and $M'$ are the only heavy members of $\Ccal_{G}(x)$. Let $Z'$ be the block of $M'$ that contains $x$.
The flaps of $Z$ that do not contain $Z'$ are not heavy: for the $z$-flaps with $z\in V(Z)\setminus\{x\}$, because they have fewer vertices than $M$, and for the $x$-flaps, because the only $x$-flap of $Z$ that is heavy is $M'$, which contains $Z'$. The flaps of $Z'$ that do not contain $Z$ are not heavy either: for the $x$-flaps, because $M$ and $M'$ are the only heavy members of $\Ccal_{G}(x)$, and, for the $z$-flaps with $z\in V(Z')\setminus\{x\}$, by $(\ast)$, because $M$ is a heavy $x$-flap of $Z'$.
The block $Z$ is not a bridge. Otherwise, let $y$ be its other endpoint: $x$ is an extreme of $Z$, because $M'$ is a heavy $x$-flap of $Z$, and $y$ is an extreme of $Z$, because ${F}_{G}(Z,y)=M-x$ is not a caterpillar (\autoref{obs:non_apex_member}); and $Z$ is not weak, because $M-x$ is not a caterpillar and the member of $\Ccal_{G}(y)$ that contains $x$ contains $M'$, so, after removing $y$, it is not a caterpillar. Then $Z$ is the block of a bulb of $G$, a contradiction. In the same way, exchanging $M$ and $M'$, $Z'$ is not a bridge.
By \autoref{lem:enhancement_two_blocks}, there are vertices $a_{1}\in V(Z)\setminus\{x\}$ and $a_{2}\in V(Z')\setminus\{x\}$ such that the $(a_{1},a_{2})$-enhancement $G^{*}$ of $G$ belongs to $\Dcal$ and has exactly two bulbs. We set $\frak{h}(G)=G^{*}\in\Ccal^{(2)}_{n+6}$.

\medskip
\noindent\emph{The map $\frak{h}$ is injective.} If $\frak{h}(G)$ is a 1-graph, then $G$ is its graph. Otherwise, $G$ is obtained from $\frak{h}(G)$ by removing the vertices $n+1,\ldots,n+6$ (see the definition of enhancements in \autoref{sec:decomposing_graphs}).
For unlabeled graphs, we apply $\frak{h}$ to one fixed graph with vertex set $[n]$ of each isomorphism class, and we use instead that $G$ is obtained from $\frak{h}(G)$ by removing the vertices of its two extremal attachments other than their roots. Indeed, the extremal poles of $\frak{h}(G)$ are $a_{1}$ and $a_{2}$: in Case 2, by \autoref{lem:enhancement_two_blocks}; in Case 1, $Z$ is the block of the unique bulb of $\frak{h}(G)$ (\autoref{lem:enhancement_one_block}), $a_{1}$ and $a_{2}$ are extremes of $Z$ in $\frak{h}(G)$ by \autoref{obs:non_apex_member} (the copies of \raisebox{-2ex}{\pwfigh{.79cm}{k4minus}} at $a_{1}$ and $a_{2}$ are not apex caterpillars), and $Z$ has at most two extremes (\autoref{lem:block_two_poles}). For $i\in[2]$, the members of $\Ccal_{\frak{h}(G)}(a_{i})$ are the member that contains the block of the bulb with pole $a_{i}$, the copy of \raisebox{-2ex}{\pwfigh{.79cm}{k4minus}} at $a_{i}$, which is not an apex caterpillar, and the $a_{i}$-flaps of $Z$ or of $Z'$ in $G$, which are apex caterpillars. So the extremal attachment at $a_{i}$ is the copy at $a_{i}$.
\end{proof}

\section{The structure of bulbs}\label{sec:structure_of_bulbs}

\paragraph{Types of bulbs.}
Let $G\in\Dcal$ and let ${\bf B}=(B,p_{1},p_{2})$ be a bulb
of $G$. The block $\overline{B}$ of ${\bf B}$, that is, the block of $B$ that contains the poles $p_{1}$ and $p_{2}$, is also called the \emph{central block} of ${\bf B}$.
Recall that ${\bf B}$ is trivial if its block is a bridge, that is, if its graph has only one edge.
For a path $P$, we denote by $|P|$ the number of vertices of $P$; the \emph{length} of $P$ is its number of edges, that is, $|P|-1$.
We say that ${\bf B}$ is a \emph{2-bulb} if the maximum number of internally vertex-disjoint $(p_{1},p_{2})$-paths in $B$ is two, and a \emph{3-bulb} if there are at least three internally vertex-disjoint $(p_{1},p_{2})$-paths in $B$.
As $\overline{B}$ is 2-connected when ${\bf B}$ is not trivial, every non-trivial bulb is a 2-bulb or a 3-bulb (see \autoref{fig:bulb_paths_chords}).

The following observation holds because $\obspwpw{8-2-1}$ is an obstruction.
\begin{observation}
\label{obs:two_long_paths}
Let ${\bf B}=(B,p_{1},p_{2})$ be a non-trivial bulb of a graph $G\in \Dcal$.
Then there are at most two internally vertex-disjoint $(p_{1},p_{2})$-paths of length at least 3 in $B$.
\end{observation}

\subsection{The central block of a bulb}\label{sec:central_block}

\paragraph{{\bf B}-paths.}

Let $G\in\Dcal$ and let ${\bf B}=(B,p_{1},p_{2})$ be a non-trivial bulb of $G$ whose central block is $\overline{B}$. Among all pairs of internally vertex-disjoint $(p_{1},p_{2})$-paths of $B$, let $P_{\rm up}$ and $P_{\rm down}$ be such that $|P_{\rm up}|+|P_{\rm down}|$ is maximum and, subject to this, the number of $x$-flaps of $\overline{B}$, over all non-pole vertices $x$ of $P_{\rm up}\cup P_{\rm down}$, is maximum.

We call $P_{\rm up}$  the \emph{up-path} of ${\bf B}$ and $P_{\rm down}$   the \emph{down-path}.
We refer to $P_{\rm up}$ and $P_{\rm down}$  as   the \emph{${\bf B}$-paths}.
The two ${\bf B}$-paths are not unique. By \autoref{lem:bpaths_choice} at the end of this subsection, two choices of them differ only by the names of the two paths and by the exchange of some pairs of vertices of degree two in $B$ that have the same two neighbors, and all choices give the same case and the same decomposition in the classification of bulbs (\autoref{sec:bulb_classification}).

\begin{figure}[ht]
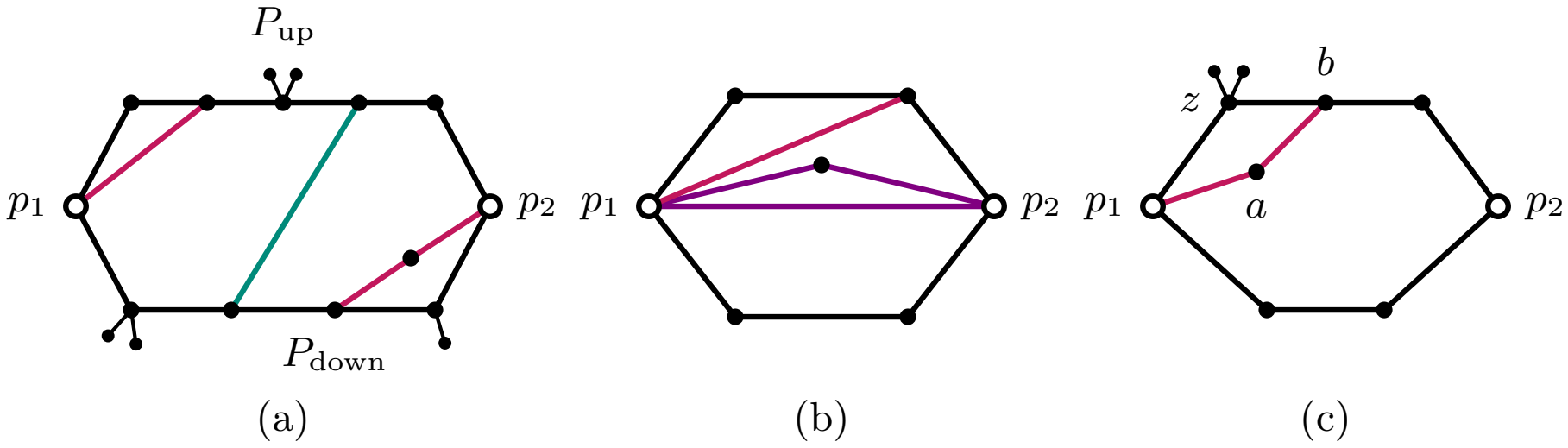

\begin{center}
\pwfigs{\bulbfigscale}{bulbpathschords}
\end{center}
\caption{(a) A 2-bulb. Its central block is drawn with thick lines and its implants (defined in \autoref{sec:bulb_outside_central_block}) with thin lines. The ${\bf B}$-paths are black; the up-chord and the down-chord are \textcolor{pwPencil}{rose}, and the crossing chord is \textcolor{pwCross}{teal}.
(b) A 3-bulb whose ${\bf B}$-paths have length three, with an up-chord (\textcolor{pwPencil}{rose}) and two horizontal chords (\purple{purple}).
(c) The second criterion in the choice of the ${\bf B}$-paths: the paths $p_{1}zb$ and $p_{1}ab$ have the same length, and the up-path goes through $z$, which has a flap; then $a$ has degree two, and $p_{1}ab$ is an up-chord (\textcolor{pwPencil}{rose}).}
\label{fig:bulb_paths_chords}
\end{figure}

When there is a choice, the second criterion puts the vertices that have flaps on the cycle $P_{\rm up}\cup P_{\rm down}$. For example (see \autoref{fig:bulb_paths_chords}(c)), let $p_{1}ab$ and $p_{1}zb$ be two paths of $B$ with $b\neq p_{2}$, and suppose that one choice of the up-path starts with $p_{1}ab$ and another choice, of the same length and with the same down-path, starts with $p_{1}zb$. If $z$ has a flap and $a$ has none, the second criterion selects the up-path through $z$, and then the vertex $a$, which is not on the cycle, has degree two in $B$. If both $a$ and $z$ have a flap, then $G$ contains $\obspwpw{8-2-4}$ as a minor, so this does not happen. The second criterion is used in this way in Fact~3 below and, for horizontal chords, in the paragraph on completeness.

\paragraph{Chords.}
A \emph{chord} of ${\bf B}$ is a path of $B$ that is not a subpath of the cycle $P_{\rm up}\cup P_{\rm down}$, whose endpoints are in $P_{\rm up}\cup P_{\rm down}$, and whose internal vertices are not in $P_{\rm up}\cup P_{\rm down}$.
 We classify  them  as follows (see \autoref{fig:bulb_paths_chords}).
\begin{itemize}
\item A  \emph{horizontal chord} has the  poles of ${\bf B}$ as endpoints.
\item An \emph{up-chord} has its endpoints in  $P_{\rm up}$ and one of them is not a pole.
\item A \emph{down-chord} has its endpoints in  $P_{\rm down}$ and one of them is not a pole.
\item In a  \emph{crossing chord}, one endpoint is an internal  vertex of $P_{\rm up}$ and the other one is an internal vertex of  $P_{\rm down}$.
\end{itemize}
We observe the following facts about chords:
\begin{enumerate}[label=Fact~\arabic*.,leftmargin=*]
\item  Only 3-bulbs may have a horizontal chord (a horizontal chord is a third $(p_{1},p_{2})$-path); conversely, every 3-bulb has a horizontal chord (\autoref{obs:three_bulb_horizontal_chord}). Only 2-bulbs may have crossing chords: the endpoints of a horizontal chord and of a crossing chord alternate on the cycle $P_{\rm up}\cup P_{\rm down}$, so, if a 3-bulb had a crossing chord, $G$ would contain $\obspwpw{4-3-1}$ as a minor (see Fact~4).%
\item In an up-chord or a down-chord, exactly one of the endpoints is a pole, because $$
\{\obspwpw{9-4-2},
\obspwpw{11-3-1},
\obspwpw{13-2-1}\}
\subseteq
{\bf obs}({\cal G}).$$
\item An up-chord or a down-chord has length at most two, and, if it has length two, its internal vertex has degree two in $B$. This follows
from the maximality of the choice of $P_{\rm up}$ and $P_{\rm down}$ (with both criteria, see the example above) and the fact that $$\{\obspwpw{4-3-1},\obspwpw{8-2-2},\obspwpw{8-2-1},\obspwpw{8-2-3},\obspwpw{8-2-4}\}\subseteq{\bf obs}({\cal G}).$$
The obstruction $\obspwpw{4-3-1}$, that is, $K_{4}$, is used as follows. Let $w$ be the internal vertex of a chord of length two with endpoints $a$ and $c$, and suppose that $w$ has a neighbor in $\overline{B}$ other than $a$ and $c$. As $\overline{B}$ is 2-connected, there is a path $R$ from $w$ to a vertex $z$ of $P_{\rm up}\cup P_{\rm down}$ that contains neither the edge $wa$ nor the edge $wc$ and has no internal vertex on $P_{\rm up}\cup P_{\rm down}$. If $z\in\{a,c\}$, then $R$ and one of the edges $wa$, $wc$ form a chord of length at least three with endpoints $a$ and $c$, which is excluded. Otherwise, the cycle $P_{\rm up}\cup P_{\rm down}$, the chord and $R$ form a subdivision of $K_{4}$, a contradiction. So, if $w$ has degree at least three in $B$, then $w$ has a flap.
 \item The endpoints of two chords do not alternate on the cycle $P_{\rm up}\cup P_{\rm down}$: if $P$ and $Q$ are chords of ${\bf B}$ and $a$ and $c$ are the endpoints of $P$, then both endpoints of $Q$ belong to one of the two $(a,c)$-paths of $P_{\rm up}\cup P_{\rm down}$.
Indeed, suppose that $Q$ has an endpoint $b$ that is an internal vertex of one of these $(a,c)$-paths and an endpoint $d$ that is an internal vertex of the other.
The internal vertices of chords are not on $P_{\rm up}\cup P_{\rm down}$, so a common vertex of $P$ and $Q$ is an internal vertex of both.
If $P$ and $Q$ have no common vertex, then $P_{\rm up}\cup P_{\rm down}\cup P\cup Q$ is a subdivision of $K_{4}$ with branch vertices $a$, $b$, $c$ and $d$.
Otherwise, let $w$ be the first vertex of $P$, from $a$, that belongs to $Q$; then the cycle $P_{\rm up}\cup P_{\rm down}$, the subpath of $P$ from $a$ to $w$, and the subpaths of $Q$ from $w$ to $b$ and from $w$ to $d$ form a subdivision of $K_{4}$ with branch vertices $a$, $b$, $d$ and $w$.
In both cases, $G$ contains $K_{4}$ as a minor, which is not possible, as $K_{4}$ has pathwidth three.
 \end{enumerate}

 For $i\in[2]$, a \emph{$p_{i}$-up-chord} of $\mathbf{B}$ is an up-chord that contains $p_{i}$, and a \emph{$p_{i}$-down-chord} of $\mathbf{B}$ is a down-chord that contains $p_{i}$. As $\obspwpw{4-3-1}$ is an obstruction, for $i\in[2]$, the non-pole endpoint of a $p_{i}$-up/down-chord is at least as close to $p_{i}$ in $P_{\rm up/down}$ as any non-pole endpoint of a $p_{3-i}$-up/down-chord; the two endpoints may coincide.

\emph{Remark.} The central block $\overline{B}$ is a 2-connected graph of pathwidth at most two, so, by the characterization of Barát, Hajnal, Lin, and Yang~\cite{BaratHLY12} (see \autoref{sec:minor_closed_enumeration}), it is a track.
The three graphs of this characterization, $\obspwpw{4-3-1}$, $\obspwpw{8-2-1}$, and the graph obtained from a triangle by adding, for each edge, a new vertex adjacent to both endpoints of this edge, are therefore the only 2-connected graphs among the 110 obstructions.
Facts~1--4 are proved directly from the obstructions; they also give the position of the poles $p_{1}$ and $p_{2}$ with respect to the chords, which the classification of bulbs uses. We do not use~\cite{BaratHLY12} in the proofs.

\begin{figure}[ht]
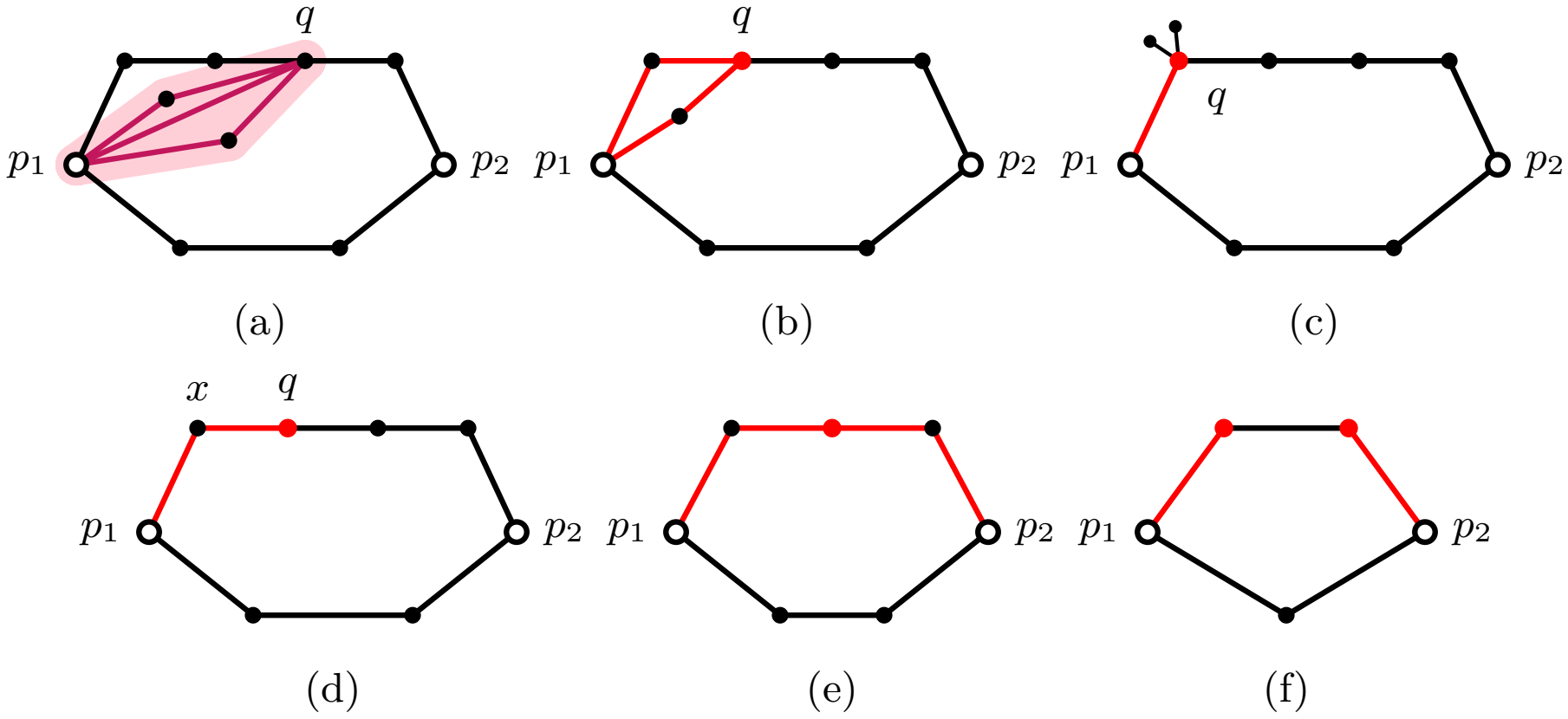

\begin{center}
\pwfigs{\bulbfigscale}{bulblinks}
\end{center}
\caption{(a) A $p_{1}$-up-link $(L,p_{1},q)$ (its edges are \textcolor{pwPencil}{rose}, and it is shaded in pink): $L$ consists of the edge $p_{1}q$ and two paths of length two.
(b)--(d) The $p_{1}$-up-lateral link (\red{red} edges) and the $p_{1}$-up-base $q$ (\red{red} vertex) in the cases (i), (ii) and (iii) of the definition.
(e) Both up-lateral links (\red{red}) end at the same vertex, an up-colliding base.
(f) $P_{\rm up}$ has two internal vertices, both of degree two: by (ii), both up-lateral links are edges, and the two up-bases are adjacent.}
\label{fig:bulb_links}
\end{figure}

\paragraph{Up and down links.}
Let $i\in[2]$.
A \emph{$p_{i}$-up-link} of ${\bf B}$ is a 2-graph ${\bf L}=(L,p_{i},q)$ such that
 $L=\cupall {\cal L}$, where ${\cal L}$ is the set of all $p_{i}$-up-chords of $\mathbf{B}$ whose endpoints are $p_{i}$ and $q$, and ${\cal L}\neq\emptyset$ (see \autoref{fig:bulb_links}(a)).
By Fact~3, $L$ consists of the edge $p_{i}q$, if it is in $B$, and of paths of length two whose middle vertices have degree two in $B$.
The subpath of $P_{\rm up}$ from $p_{i}$ to $q$ has length at least two. Otherwise, it is the edge $p_{i}q$, which is then not a chord; so $L$ contains a path $p_{i}wq$ of length two, and replacing the edge $p_{i}q$ of $P_{\rm up}$ by this path gives a longer up-path.
The \emph{$p_{i}$-down-links} are defined in the same way.

\paragraph{Lateral links and bases.}
Let $i\in[2]$ and assume that $P_{\rm up}$ has at least one internal vertex. Let $x$ be the neighbor of $p_{i}$ in $P_{\rm up}$.
The \emph{$p_{i}$-up-lateral link} of ${\bf B}$ is the 2-graph ${\bf L}=(L,p_{i},q)$ defined as follows, and the vertex $q$ is the \emph{$p_{i}$-up-base} of ${\bf B}$ (see \autoref{fig:bulb_links}(b)--(d)).
\begin{enumerate}[label=(\roman*)]
\item If there is a $p_{i}$-up-link $(L',p_{i},q)$ such that the subpath $\widetilde{P}$ of $P_{\rm up}$ from $p_{i}$ to $q$ has length two and its internal vertex $x$ has degree two in $B$, then $L=L'\cup\widetilde{P}$. In this case, we no longer consider $(L',p_{i},q)$ as a $p_{i}$-up-link.
\item Otherwise, if $x$ has degree at least three in $B$, or $x$ is the only internal vertex of $P_{\rm up}$, or $P_{\rm up}$ has exactly two internal vertices and both have degree two in $B$, then $L$ is the edge $p_{i}x$, and $q=x$.
\item Otherwise, $x$ has degree two in $B$ and its other neighbor $y$ in $P_{\rm up}$ is not a pole; then $L$ is the path $p_{i}xy$, and $q=y$.
\end{enumerate}
In case (i), $\widetilde{P}$ can be replaced by any $p_{i}$-up-chord of length two in $L'$, if there is one; then the choice of $P_{\rm up}$ is not unique (see \autoref{lem:bpaths_choice} and the paragraph after it).
The $p_{i}$-up-lateral link contains all these paths.
For example, in the graph  \raisebox{-.4ex}{\pwfigh{0.5cm}{colisionmarg1}}, case (ii) applies at both poles, because $P_{\rm up}$ has two internal vertices of degree two, and the  $p_{1}$-up-base and the $p_{2}$-up-base are adjacent (see also \autoref{fig:bulb_links}(f)).
If the $p_{1}$-up-lateral link and the $p_{2}$-up-lateral link have a common
vertex, this vertex is their base, that is, the $p_{1}$-up-base and the $p_{2}$-up-base are the same.
Indeed, let $v$ be a common vertex. Each of the two links contains only one pole, so $v$ is not a pole. An internal vertex of an up-chord has degree two in $B$ and only one of its neighbors is a pole, so it is not in both links. Hence $v$ is an internal vertex of $P_{\rm up}$. Suppose that $v$ is not the $p_{1}$-up-base. Then case~(i) or~(iii) applies at $p_{1}$, the vertex $v$ has degree two in $B$, and its neighbors are $p_{1}$ and the $p_{1}$-up-base. So $v$ is not adjacent to $p_{2}$, and therefore $v$ is the $p_{2}$-up-base, case~(i) or~(iii) applies at $p_{2}$, and $P_{\rm up}$ has exactly two internal vertices. As $v$ has degree two in $B$, no $p_{2}$-up-link ends at $v$; so case~(i) does not apply at $p_{2}$. In case~(iii), both internal vertices of $P_{\rm up}$ have degree two in $B$, and then case~(ii) applies at $p_{2}$, a contradiction. So $v$ is the $p_{1}$-up-base. In the same way, $v$ is the $p_{2}$-up-base.
If the two up-lateral links have a common vertex, we call this vertex an \emph{up-colliding base} and we call the bulb ${\bf B}$ \emph{up-collisional}. For example, in


\raisebox{-.4ex}{\pwfigh{0.5cm}{colisionmarg2}}, in
\raisebox{-.4ex}{\pwfigh{0.5cm}{colisionmarg3}} and in \autoref{fig:bulb_links}(e) the
$p_{1}$-up-base and the $p_{2}$-up-base are the same \red{red}  vertex.

All the above observations and definitions have analogs if we exchange up and down.

\paragraph{Crossing links.}
A crossing chord of ${\bf B}$ has length at most two, because $\obspwpw{8-2-3}\in {\bf obs}({\cal G})$; and, if it has length two, then its internal vertex has degree two in $B$: it has no other neighbor in $\overline{B}$, by the argument with $K_{4}$ in Fact~3, and it has no flap, because $\obspwpw{8-2-4}\in {\bf obs}({\cal G})$.
A \emph{crossing link} of ${\bf B}$
 is a 2-graph ${\bf L}=(L,q_{\rm up},q_{\rm down})$ such that
 $L=\cupall {\cal L},$ where ${\cal L}$ is the set of all crossing chords of ${\bf B}$
whose endpoints are $q_{\rm up}\in V(P_{\rm up})$ and $q_{\rm down}\in V(P_{\rm down})$, and ${\cal L}\neq\emptyset$.

\begin{figure}[ht]
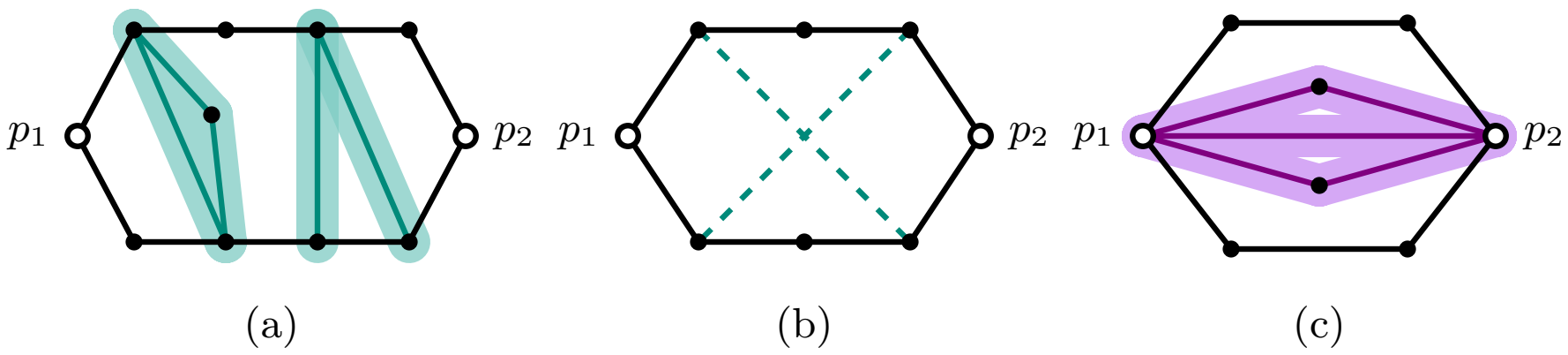

\begin{center}
\pwfigs{\bulbfigscale}{bulbcrossing}
\end{center}
\caption{(a) Three crossing links (drawn in \textcolor{pwCross}{teal} and shaded in light teal); two of them have a common endpoint on $P_{\rm up}$. Any two crossing links are parallel.
(b) Two crossing chords (dashed) whose crossing links are not parallel: this does not happen, as $G$ would contain $K_{4}$ as a minor.
(c) A 3-bulb whose ${\bf B}$-paths have length three, and its horizontal link (drawn in \purple{purple} and shaded in light purple), made of the edge $p_{1}p_{2}$ and two paths of length two.}
\label{fig:bulb_crossing_horizontal}
\end{figure}

If ${\bf L}_{1}=(L_{1},q_{\rm up}^1,q_{\rm down}^1)$ and ${\bf L}_{2}=(L_{2},q_{\rm up}^2,q_{\rm down}^2)$ are two distinct crossing links of ${\bf B}$, then  they are \emph{parallel}
in the sense that there is no $i\in[2]$ such that $q_{\rm up}^1$ is closer to $p_{i}$
in $P_{\rm up}$ than $q_{\rm up}^2$, and  $q_{\rm down}^2$ is closer to $p_{i}$
in $P_{\rm down}$ than $q_{\rm down}^1$
(otherwise $G$ would contain $\obspwpw{4-3-1}$ as a minor; see \autoref{fig:bulb_crossing_horizontal}(b)). Two crossing links may have a common endpoint (see \autoref{fig:bulb_crossing_horizontal}(a)).

\paragraph{Horizontal links.} If ${\bf B}$ has a horizontal chord, then we take the union $L$ of all horizontal chords and we call ${\bf L}=(L,p_{1},p_{2})$ the \emph{horizontal link} of ${\bf B}$ (which is  unique if it  exists).
By the maximality of $|P_{\rm up}|+|P_{\rm down}|$, if $L$ contained a $(p_{1},p_{2})$-path of length at least three, then $P_{\rm up}$ and $P_{\rm down}$ would also have length at least three, contrary to \autoref{obs:two_long_paths}.
Hence every $(p_{1},p_{2})$-path in $L$ has length at most two.
If one of $P_{\rm up}$ and $P_{\rm down}$ has length two and its internal vertex has degree two in $B$, it can be exchanged with a $(p_{1},p_{2})$-path of length two in $L$; this is the only ambiguity in the choice of the ${\bf B}$-paths that $L$ creates (see \autoref{lem:bpaths_choice}).
The ${\bf B}$-paths of a 3-bulb may have length greater than two (see \autoref{fig:bulb_paths_chords}(b) and \autoref{fig:bulb_crossing_horizontal}(c)).

\begin{observation}
\label{obs:three_bulb_horizontal_chord}
A non-trivial bulb ${\bf B}$ is a 3-bulb if and only if it has a horizontal chord.
\end{observation}

\begin{proof}
A horizontal chord is a $(p_{1},p_{2})$-path different from $P_{\rm up}$ and $P_{\rm down}$ and with no internal vertex in $P_{\rm up}\cup P_{\rm down}$, so a bulb with a horizontal chord is a 3-bulb.

Conversely, let ${\bf B}$ be a 3-bulb and let $C=P_{\rm up}\cup P_{\rm down}$. Every $(p_{1},p_{2})$-path of $B$ is contained in the block $\overline{B}$, so $\overline{B}$ has three internally vertex-disjoint $(p_{1},p_{2})$-paths.
A \emph{$C$-bridge} is either an edge of $\overline{B}$ that is not in $C$ and has both endpoints in $C$, or the subgraph made of a connected component $K$ of $\overline{B}-V(C)$, the edges between $K$ and $C$, and their endpoints. The \emph{feet} of a $C$-bridge are its vertices in $C$. As $\overline{B}$ is 2-connected, every $C$-bridge has at least two feet.
As $\obspwpw{4-3-1}$ is an obstruction, $\overline{B}$ has no $K_{4}$ minor, and this gives the following two properties.
\begin{enumerate}[label=(\alph*)]
\item Every $C$-bridge has exactly two feet. Indeed, if a $C$-bridge has three feet $a$, $b$ and $c$, then it contains a vertex $t$ and three paths from $t$ to $a$, $b$ and $c$ that have only $t$ in common, and these paths together with $C$ form a subdivision of $K_{4}$.
\item There are no two $C$-bridges with feet $a,b$ and $c,d$ that appear in the order $a,c,b,d$ along $C$. Indeed, otherwise $C$, a path from $a$ to $b$ in the first $C$-bridge and a path from $c$ to $d$ in the second one form a subdivision of $K_{4}$.
\end{enumerate}
A $C$-bridge whose feet are $p_{1}$ and $p_{2}$ contains a horizontal chord. Suppose, toward a contradiction, that there is no such $C$-bridge.
We orient both ${\bf B}$-paths from $p_{1}$ to $p_{2}$. If the two feet of a $C$-bridge are on the same ${\bf B}$-path (one of them may be a pole), the subpath between them is the \emph{interval} of the $C$-bridge. The other $C$-bridges, which we call \emph{transversal}, have one foot that is an internal vertex of $P_{\rm up}$ and one that is an internal vertex of $P_{\rm down}$. By (b), two intervals on the same ${\bf B}$-path are nested or have no common internal vertex.

Let $P$ be a ${\bf B}$-path with an internal vertex, and let $x$ be the neighbor of $p_{1}$ in $P$. We define an internal vertex $u$ of $P$ that is not an internal vertex of an interval on $P$. If $x$ is not an internal vertex of an interval, let $u=x$. Otherwise, $x$ is an internal vertex of an interval that starts at $p_{1}$; let $[p_{1},u]$ be a maximal interval that starts at $p_{1}$. Then $u\neq p_{2}$, because no $C$-bridge has feet $p_{1}$ and $p_{2}$, and an interval $[v,w]$, where $v$ comes before $w$ on $P$, that has $u$ as an internal vertex would contradict (b) if $v\neq p_{1}$ and the maximality of $[p_{1},u]$ if $v=p_{1}$.

Suppose first that one of the ${\bf B}$-paths, say $P_{\rm down}$, is the edge $p_{1}p_{2}$. Then every $C$-bridge has its feet in $P_{\rm up}$, and with $u$ defined as above for $P=P_{\rm up}$, both feet of every $C$-bridge are in the subpath of $P_{\rm up}$ from $p_{1}$ to $u$, or both in the subpath from $u$ to $p_{2}$. Hence $u$ separates $p_{1}$ from $p_{2}$ in the graph obtained from $\overline{B}$ by removing the edge $p_{1}p_{2}$, and $\overline{B}$ has at most two internally vertex-disjoint $(p_{1},p_{2})$-paths, a contradiction.

Suppose now that both ${\bf B}$-paths have internal vertices. Then $p_{1}$ and $p_{2}$ are not adjacent, as an edge $p_{1}p_{2}$ would be a $C$-bridge with feet $p_{1}$ and $p_{2}$. We choose an internal vertex $u$ of $P_{\rm up}$ and an internal vertex $d$ of $P_{\rm down}$ as follows.
If there is a transversal $C$-bridge, let $u$ be the first vertex of $P_{\rm up}$ that is a foot of a transversal $C$-bridge, and let $d$ be the first vertex of $P_{\rm down}$ that is a foot of a transversal $C$-bridge with foot $u$. By (b), $u$ is not an internal vertex of an interval on $P_{\rm up}$, $d$ is not an internal vertex of an interval on $P_{\rm down}$, and every transversal $C$-bridge has a foot on $P_{\rm up}$ that is not before $u$ and a foot on $P_{\rm down}$ that is not before $d$.
If there is no transversal $C$-bridge, we define $u$ and $d$ as above, for $P=P_{\rm up}$ and for $P=P_{\rm down}$.
In both cases, both feet of every $C$-bridge are in the union of the subpath of $P_{\rm up}$ from $p_{1}$ to $u$ and the subpath of $P_{\rm down}$ from $p_{1}$ to $d$, or both in the union of the subpath of $P_{\rm up}$ from $u$ to $p_{2}$ and the subpath of $P_{\rm down}$ from $d$ to $p_{2}$. Hence $\{u,d\}$ separates $p_{1}$ from $p_{2}$ in $\overline{B}$, and by Menger's theorem $\overline{B}$ has at most two internally vertex-disjoint $(p_{1},p_{2})$-paths, a contradiction.
\end{proof}

\paragraph{Completeness.}
The definitions above describe the whole central block $\overline{B}$ of ${\bf B}$: every vertex of $\overline{B}$ belongs to $P_{\rm up}$ or to $P_{\rm down}$, or to an up/down link, or to a $p_{i}$-up/down-lateral link, or to a crossing link, or to the horizontal link (if they exist).
Every vertex of $\overline{B}$ that is not on the cycle $P_{\rm up}\cup P_{\rm down}$
has degree two in $B$.
Indeed, let $w$ be a vertex of $\overline{B}$ that is not on the cycle $C=P_{\rm up}\cup P_{\rm down}$. As $\overline{B}$ is 2-connected, there are two paths from $w$ to $C$ that have only $w$ in common and no internal vertex in $C$; their union is a chord, and $w$ is one of its internal vertices.
Every chord has length at most two (Fact~3 and the paragraphs on crossing and horizontal links), so $w$ is the middle vertex of a chord of length two.
For up-chords and down-chords, $w$ has degree two in $B$ by Fact~3, and for crossing chords by $\obspwpw{8-2-4}$, as shown above.
For a horizontal chord, suppose that $w$ has degree at least three in $B$. Then $w$ has a flap: otherwise $w$ has a neighbor in $\overline{B}$ other than $p_{1}$ and $p_{2}$, which is on $C$ because chords have length at most two, and $w$ is the middle vertex of an up-, down- or crossing chord, which we have just excluded. By the second criterion in the choice of the ${\bf B}$-paths, every ${\bf B}$-path of length two has a middle vertex with a flap. No ${\bf B}$-path is the edge $p_{1}p_{2}$, because replacing this edge by the horizontal chord $p_{1}wp_{2}$ would increase $|P_{\rm up}|+|P_{\rm down}|$. Depending on whether two, one or none of the ${\bf B}$-paths have length two, $G$ contains $\obspwpw{8-2-4}$, $\obspwpw{8-2-3}$ or $\obspwpw{8-2-2}$ as a minor, a contradiction.

\paragraph{Other choices of the ${\bf B}$-paths.}
Let $C$ be a cycle of $B$ that contains $p_{1}$ and $p_{2}$. As $C$ is 2-connected and contains both poles, $C$ is contained in $\overline{B}$.
A \emph{chord of $C$} is a path of $B$ that is not a subpath of $C$, whose endpoints are in $C$, and whose internal vertices are not in $C$. So the chords of ${\bf B}$ are the chords of the cycle $P_{\rm up}\cup P_{\rm down}$, and the proof of Fact~4 shows that the endpoints of two chords of $C$ do not alternate on $C$.
The \emph{number of flaps of $C$} is the sum, over all non-pole vertices $x$ of $C$, of the number of $x$-flaps of $\overline{B}$.
The union of two internally vertex-disjoint $(p_{1},p_{2})$-paths of $B$ is a cycle $C$ of $B$ through $p_{1}$ and $p_{2}$, and the sum of the numbers of vertices of the two paths is $|V(C)|+2$. So the pairs $(P_{\rm up},P_{\rm down})$ that can be chosen as the ${\bf B}$-paths, which we call the \emph{choices of the ${\bf B}$-paths}, are the pairs formed by the two $(p_{1},p_{2})$-paths of a cycle $C$ of $B$ through $p_{1}$ and $p_{2}$, in either order, such that $|V(C)|$ is maximum and, subject to this, the number of flaps of $C$ is maximum.

\begin{lemma}\label{lem:bpaths_choice}
Let ${\bf B}=(B,p_{1},p_{2})$ be a non-trivial bulb of a graph $G\in\Dcal$, and let $C$ be a cycle of $B$ that contains $p_{1}$ and $p_{2}$. Suppose that every chord of $C$ has length at most two and that, for every chord $awc$ of $C$ of length two, the vertex $w$ has degree two in $B$ and the vertices $a$ and $c$ are not consecutive on $C$. Then the following hold.
\begin{enumerate}[label=(\alph*)]
\item The two $(p_{1},p_{2})$-paths of $C$, in either order, are a choice of the ${\bf B}$-paths.
\item Let $C'$ be a cycle of $B$ through $p_{1}$ and $p_{2}$ whose two $(p_{1},p_{2})$-paths are a choice of the ${\bf B}$-paths. Then there are an integer $k\geq0$, distinct vertices $b_{1},\ldots,b_{k}$ of $C$ that are not poles, and middle vertices $w_{1},\ldots,w_{k}$ of distinct chords of $C$ of length two such that, for every $j\in[k]$, the vertices $b_{j}$ and $w_{j}$ have degree two in $B$ and the same two neighbors, and the map that exchanges $b_{j}$ and $w_{j}$ for every $j\in[k]$ and fixes all other vertices of $B$ is an automorphism of $B$ that maps $C$ to $C'$. In particular, this automorphism fixes $p_{1}$ and $p_{2}$, and it maps the two $(p_{1},p_{2})$-paths of $C$ to the two $(p_{1},p_{2})$-paths of $C'$.
\end{enumerate}
\end{lemma}

\begin{proof}
Let $w$ be a vertex of $\overline{B}$ that is not in $C$. As in the paragraph on completeness, $w$ is an internal vertex of a chord of $C$, because $\overline{B}$ is 2-connected. As the chords of $C$ have length at most two, $w$ is the middle vertex of a chord of length two, so $w$ has degree two in $B$ and its two neighbors are in $C$.

Let $C'$ be a cycle of $B$ through $p_{1}$ and $p_{2}$. Then $C'$ is contained in $\overline{B}$, and, by the previous paragraph, every vertex of $C'$ that is not in $C$ is the middle vertex of a chord of $C$ of length two, whose two edges are in $C'$. So every edge of $C'$ is in $C$ or in a chord of $C$ that is a subpath of $C'$. Let $k$ be the number of chords of $C$ that are subpaths of $C'$. We show by induction on $k$ that $|V(C')|\leq|V(C)|$, and that, if $|V(C')|=|V(C)|$, then the following holds.
\begin{itemize}
\item[$(\star)$] The $k$ chords of $C$ in $C'$ have length two, and, if $a_{j}w_{j}c_{j}$, $j\in[k]$, are these chords, then there are distinct vertices $b_{1},\ldots,b_{k}$ of $C$ that are not in $C'$ such that, for every $j\in[k]$, $a_{j}b_{j}c_{j}$ is a subpath of $C$, and $C'$ is obtained from $C$ by replacing the path $a_{j}b_{j}c_{j}$ with the path $a_{j}w_{j}c_{j}$ for every $j\in[k]$.
\end{itemize}
If $k=0$, then $C'$ is contained in $C$, so $C'=C$. Let $k\geq1$, let $K$ be a chord of $C$ in $C'$, with endpoints $a$ and $c$, and let $R$ be the $(a,c)$-path obtained from $C'$ by removing the edges and the internal vertices of $K$. Let $A_{1}$ and $A_{2}$ be the two $(a,c)$-paths of $C$. The vertices $a$ and $c$ are not consecutive on $C$: if $K$ has length one, then $K$ is an edge that is not in $C$, and if $K$ has length two, this is an assumption of the lemma. So $A_{1}$ and $A_{2}$ have length at least two.
Suppose that $R$ contains an internal vertex $u_{1}$ of $A_{1}$ and an internal vertex $u_{2}$ of $A_{2}$. The subpath of $R$ between $u_{1}$ and $u_{2}$ contains neither $a$ nor $c$, and no edge of $C$ joins an internal vertex of $A_{1}$ to an internal vertex of $A_{2}$. So this subpath contains a chord of $C$ with one endpoint in $A_{1}$ and one endpoint in $A_{2}$, both different from $a$ and $c$. The endpoints of this chord and of $K$ alternate on $C$, which is not possible, by the proof of Fact~4.
So we may assume that $R$ contains no internal vertex of $A_{2}$. As the internal vertices of $K$ are not poles, $R$ contains $p_{1}$ and $p_{2}$, so $C''=R\cup A_{2}$ is a cycle through $p_{1}$ and $p_{2}$, and the chords of $C$ in $C''$ are the $k-1$ chords of $C$ in $R$. By induction, $|V(C'')|\leq|V(C)|$. The length of a cycle is its number of vertices, the length of $C'$ is the sum of the lengths of $R$ and $K$, and the length of $C''$ is the sum of the lengths of $R$ and $A_{2}$. As $K$ has length at most two and $A_{2}$ has length at least two, $|V(C')|\leq|V(C'')|\leq|V(C)|$.
If $|V(C')|=|V(C)|$, then $|V(C'')|=|V(C)|$, and $K$ and $A_{2}$ have length two. Let $K=awc$ and $A_{2}=abc$. The vertex $b$ is in $C''$, and it is not in $C'$, as it is neither in $R$ nor in $K$. By induction, $(\star)$ holds for $C''$ and its $k-1$ chords of $C$; the vertices given by $(\star)$ for $C''$ are not in $C''$, so they are different from $b$, and they are not in $C'$. As $C'$ is obtained from $C''$ by replacing $abc$ with $awc$, $(\star)$ holds for $C'$.

Suppose now that $|V(C')|=|V(C)|$, and let $a_{j}w_{j}c_{j}$ and $b_{j}$, $j\in[k]$, be as in $(\star)$. The vertex $b_{j}$ is not an endpoint of a chord of $C$. Indeed, as $b_{j}$ is an internal vertex of the path $a_{j}b_{j}c_{j}$ of $C$, both endpoints of such a chord would be in this path, because the endpoints of this chord and of $a_{j}w_{j}c_{j}$ do not alternate on $C$ (by the proof of Fact~4). So the chord would join $b_{j}$ to $a_{j}$ or to $c_{j}$, which are consecutive with $b_{j}$ on $C$; a chord of length one between consecutive vertices of $C$ is an edge of $C$, and a chord of length two between them is excluded by the assumptions of the lemma.
By the first paragraph of the proof, an edge of $\overline{B}$ that is incident to $b_{j}$ and not in $C$ would be a chord of $C$ or an edge of a chord of $C$ of length two. So $b_{j}$ has degree two in $\overline{B}$, its neighbors are $a_{j}$ and $c_{j}$, and $b_{j}$ has degree two in $B$ if and only if $b_{j}$ has no flap.
The vertices of $C'$ that are not in $C$ are $w_{1},\ldots,w_{k}$, which have degree two in $B$ and no flap, and the vertices of $C$ that are not in $C'$ are $b_{1},\ldots,b_{k}$. So the number of flaps of $C'$ is the number of flaps of $C$ minus the number of $b_{j}$-flaps of $\overline{B}$, $j\in[k]$.

This proves (a): every cycle $C'$ of $B$ through $p_{1}$ and $p_{2}$ satisfies $|V(C')|\leq|V(C)|$, and, if $|V(C')|=|V(C)|$, the number of flaps of $C'$ is at most the number of flaps of $C$.

For (b), let $C'$ be as in (b). By (a), $C$ and $C'$ have the same number of vertices and the same number of flaps. So $b_{1},\ldots,b_{k}$ have no flap, and, for every $j\in[k]$, the vertices $b_{j}$ and $w_{j}$ have degree two in $B$, and their neighbors are $a_{j}$ and $c_{j}$. Exchanging two vertices that have the same neighbors is an automorphism of $B$. The vertices $b_{1},\ldots,b_{k}$ are distinct and in $C$, and they are not poles, as they are not in $C'$. The vertices $w_{1},\ldots,w_{k}$ are distinct and not in $C$. So the map that exchanges $b_{j}$ and $w_{j}$ for every $j\in[k]$ and fixes all other vertices of $B$ is an automorphism of $B$. It fixes $a_{j}$ and $c_{j}$, $j\in[k]$, which are endpoints of chords, so, by $(\star)$, it maps $C$ to $C'$.
\end{proof}

We apply \autoref{lem:bpaths_choice} to $C=P_{\rm up}\cup P_{\rm down}$. By the paragraph on completeness, every chord of $C$ has length at most two, and the middle vertex of every chord of length two has degree two in $B$. The endpoints $a$ and $c$ of a chord $awc$ of length two are not consecutive on $C$: otherwise, replacing the edge $ac$ of $C$ by the path $awc$ gives a cycle through $p_{1}$ and $p_{2}$ with more vertices than $C$, contrary to the maximality of $|P_{\rm up}|+|P_{\rm down}|$.
So, by \autoref{lem:bpaths_choice}(b), every choice of the ${\bf B}$-paths is obtained from $(P_{\rm up},P_{\rm down})$ by an automorphism of $B$ as in \autoref{lem:bpaths_choice}(b) and, possibly, by the exchange of the names up and down.
Let $b_{j}$ and $w_{j}$ be two vertices exchanged by this automorphism, and let $a_{j}$ and $c_{j}$ be their neighbors. Then $a_{j}b_{j}c_{j}$ is a subpath of $C$, $a_{j}w_{j}c_{j}$ is a chord, and $b_{j}$ is not a pole. So $a_{j}w_{j}c_{j}$ is not a crossing chord: the endpoints of a crossing chord are internal vertices of different ${\bf B}$-paths, and a subpath of $C$ of length two between them has a pole as its middle vertex. Hence one of the following holds.
\begin{itemize}
\item[(E1)] The chord $a_{j}w_{j}c_{j}$ is an up-chord (the case of a down-chord is symmetric). By Fact~2, exactly one of $a_{j}$ and $c_{j}$ is a pole, say $a_{j}=p_{i}$. As $c_{j}$ is an internal vertex of $P_{\rm up}$, the path $p_{i}b_{j}c_{j}$ is the subpath of $P_{\rm up}$ from $p_{i}$ to $c_{j}$, and its internal vertex $b_{j}$ has degree two in $B$. So the $p_{i}$-up-lateral link of ${\bf B}$ is given by case~(i) of its definition, its base is $c_{j}$, and it contains $b_{j}$ and $w_{j}$.
\item[(E2)] The chord $a_{j}w_{j}c_{j}$ is a horizontal chord. Then ${\bf B}$ is a 3-bulb (\autoref{obs:three_bulb_horizontal_chord}), and $p_{1}b_{j}p_{2}$ is a ${\bf B}$-path of length two whose internal vertex has degree two in $B$; the exchange of $b_{j}$ and $w_{j}$ is the exchange described in the paragraph on horizontal links.
\end{itemize}

\subsection{A bulb outside its central block}\label{sec:bulb_outside_central_block}

This subsection describes the parts of a non-trivial bulb ${\bf B}=(B,p_1,p_2)$ outside its central block $\overline{B}$.

\begin{figure}[ht]
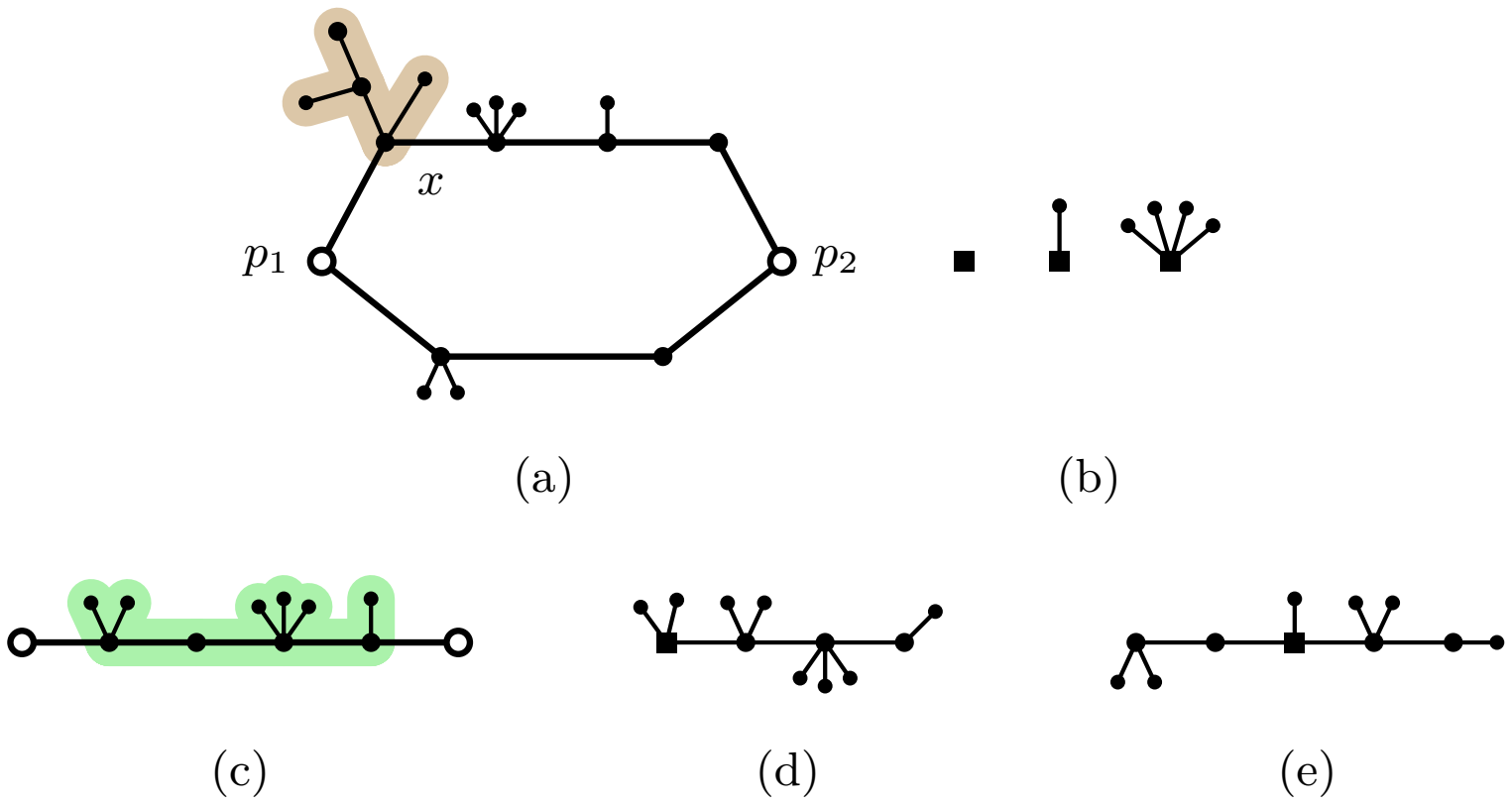

\begin{center}
\pwfigs{\bulbfigscale}{bulbimplants}
\end{center}
\caption{(a) A bulb and its implants (thin lines); the implant on $x$ is shaded in \textcolor{pwCat}{tan}.
(b) Three locks, rooted at the black squares: one without edges, a 1-lock with one edge, and a 1-lock with four edges.
(c) A sequence of four locks on the internal vertices of a path (shaded in light green); one of them has no edge.
(d) A rooted caterpillar; the longest path from its root has length four.
(e) A strong rooted double caterpillar.}
\label{fig:bulb_implants}
\end{figure}

\paragraph{Implants.}
Let $x$ be a vertex of $\overline{B}$ that is not a pole. The \emph{implant} of ${\bf B}$ on $x$ is the 1-graph ${\bf F}=(F,x)$, where $F={F}_{G}(\overline{B},x)$; that is, $F$ is the union of the graphs of the $x$-flaps of $\overline{B}$ (equivalently, of the members of $\Ccal_{B}(x)$ that contain no pole), or the graph with the single vertex $x$ if there is none (see \autoref{fig:bulb_implants}(a)).
We say that a 1-graph ${\bf F}$ is an \emph{implant} of ${\bf B}$
if it is the implant of ${\bf B}$ on some non-pole vertex of the cycle $P_{\rm up}\cup P_{\rm down}$; by the completeness of the description of $\overline{B}$, the implants on the other non-pole vertices have no edge.

\paragraph{Locks and rooted caterpillars.}
An implant is a \emph{lock} if it contains none of the 1-graphs in
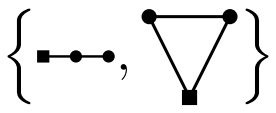
\[\left\{\dispgc{.1}{catobs},\dispgc{.65}{rroot1}\right\}\]
as a rooted minor; then it is a star rooted at its center (possibly without edges). A lock with at least one edge is a \emph{1-lock} (see \autoref{fig:bulb_implants}(b)). A  \emph{sequence  of locks} is a  (possibly empty) sequence of $r$ locks on consecutive internal vertices of $P_{\rm up}$ (or of $P_{\rm down}$; see \autoref{fig:bulb_implants}(c)). If $r\ge1$, we call it a 1-sequence of locks, and if $r\ge2$ a 2-sequence of locks.

A connected 1-graph, for instance an implant, is a \emph{rooted caterpillar} if it contains none of the 1-graphs in
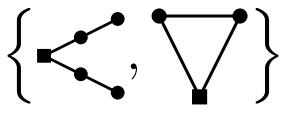
\[\left\{\dispgc{.6}{catobs2},\dispgc{.65}{rroot1}\right\}\]
as a rooted minor.
A \emph{rooted $r$-caterpillar}, for some $r\geq 1$, is a rooted caterpillar in which the longest path starting from the root has length at least $r$ (see \autoref{fig:bulb_implants}(d)).
Every lock is a rooted caterpillar.

\paragraph{Double caterpillars.}
 A \emph{rooted double caterpillar} is a 1-graph $(F,x)$, where $F$ is the graph obtained from two rooted caterpillars by identifying their roots, and $x$ is the vertex obtained by this identification.
A rooted double caterpillar is \emph{strong} if it is not a rooted caterpillar (see \autoref{fig:bulb_implants}(e)).

The next observation characterizes the rooted double caterpillars by rooted minors, with the three rooted graphs of the definition of extremes. We use it in the proof of \autoref{obs:implant_double_caterpillar}.

\begin{observation}
\label{obs:double_caterpillar_minors}
A connected 1-graph $(F,x)$ is a rooted double caterpillar if and only if it contains none of the graphs in
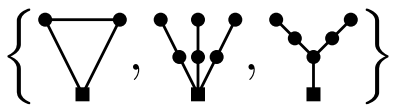
\[\left\{\dispgc{.6}{rroot1},\dispgc{.6}{rroot2},\dispgc{.6}{rroot3}\right\}\]
as a rooted minor.
\end{observation}

\begin{proof}
Suppose first that $(F,x)$ contains none of these graphs as a rooted minor. By \autoref{obs:non_apex_member}, $F$ is a caterpillar.
We root $F$ at $x$: the \emph{children} of a vertex $v$ are its neighbors that are not on the path of $F$ from $x$ to $v$.

We first show that if $F'$ is a subtree of $F$ that contains $x$, and the vertices of $F'$ that have a child in $F'$ lie on one path of $F'$ that starts at $x$, then $(F',x)$ is a rooted caterpillar. As $F'$ is a tree, $(F',x)$ does not contain \raisebox{-.4ex}{\dispg{.6}{rroot1}} as a rooted minor. Suppose that it contains \raisebox{-.4ex}{\dispg{.6}{catobs2}} as a rooted minor, with branch sets $X\ni x$, $A_{1}$, $B_{1}$, $A_{2}$, $B_{2}$, where $A_{h}$ is adjacent to $X$ and to $B_{h}$ for $h\in[2]$. For $h\in[2]$, let $a_{h}$ be the vertex of $A_{h}$ adjacent to $X$; as $A_{h}\cup B_{h}$ is connected, has at least two vertices and does not meet $X$, the vertex $a_{h}$ has a child. But neither of $a_{1}$ and $a_{2}$ is on the path from $x$ to the other, a contradiction.

Let $S$ be the spine of $F$. If $x\in V(S)$, let $S_{1}$ and $S_{2}$ be the two subpaths of $S$ that end at $x$. For $h\in[2]$, let $F_{h}$ be the tree made of $S_{h}$ and the leaves of $F$ adjacent to the vertices of $S_{h}$ other than $x$; we also put the leaves adjacent to $x$ in $F_{1}$. Then $F=F_{1}\cup F_{2}$, $V(F_{1})\cap V(F_{2})=\{x\}$, and, by the above, $(F_{1},x)$ and $(F_{2},x)$ are rooted caterpillars.
If $x\notin V(S)$ and $S$ is not empty, then $x$ is a leaf of $F$ and its neighbor $c$ is in $S$. The vertex $c$ is an endpoint of $S$: otherwise, the two neighbors of $c$ in $S$, each together with one of its neighbors other than $c$, give \raisebox{-.4ex}{\dispg{.6}{rroot3}} as a rooted minor with root $x$. So, by the above, $(F,x)$ is a rooted caterpillar.
If $S$ is empty, then $F$ is an edge, and $(F,x)$ is a rooted caterpillar.
In all cases, $(F,x)$ is a rooted double caterpillar.

Suppose now that $(F,x)$ is a rooted double caterpillar, and let $(F_{1},x)$ and $(F_{2},x)$ be rooted caterpillars such that $F=F_{1}\cup F_{2}$ and $V(F_{1})\cap V(F_{2})=\{x\}$. For $h\in[2]$, $F_{h}$ is connected and $(F_{h},x)$ does not contain \raisebox{-.4ex}{\dispg{.6}{rroot1}} as a rooted minor, so $F_{h}$ is a tree. Hence $F$ is a tree, and $(F,x)$ does not contain \raisebox{-.4ex}{\dispg{.6}{rroot1}} as a rooted minor.
No edge of $F$ joins a vertex of $F_{1}-x$ to a vertex of $F_{2}-x$. So every connected subgraph of $F-x$ lies in $F_{1}-x$ or in $F_{2}-x$, and, for $h\in[2]$, every neighbor of a vertex of $F_{h}-x$ is in $F_{h}$. Also, if a connected set $X$ of vertices of $F$ contains $x$, then $X\cap V(F_{h})$ is connected for $h\in[2]$, because, for every vertex $v$ of $X\cap V(F_{h})$, the path of $F$ from $x$ to $v$ lies in $X$ and in $F_{h}$.

Suppose that $(F,x)$ contains \raisebox{-.4ex}{\dispg{.6}{rroot2}} as a rooted minor, with branch sets $X\ni x$, $A_{1}$, $B_{1}$, $A_{2}$, $B_{2}$, $A_{3}$, $B_{3}$, where $A_{j}$ is adjacent to $X$ and to $B_{j}$ for $j\in[3]$. The three connected sets $A_{j}\cup B_{j}$, $j\in[3]$, do not contain $x$, so two of them, say $A_{1}\cup B_{1}$ and $A_{2}\cup B_{2}$, lie in $F_{h}-x$ for the same $h\in[2]$. For $j\in[2]$, every neighbor of a vertex of $A_{j}$ is in $F_{h}$, so $A_{j}$ is adjacent to $X\cap V(F_{h})$. Hence the branch sets $X\cap V(F_{h})$, $A_{1}$, $B_{1}$, $A_{2}$, $B_{2}$ give \raisebox{-.4ex}{\dispg{.6}{catobs2}} as a rooted minor of $(F_{h},x)$, which is not possible, as $(F_{h},x)$ is a rooted caterpillar.

Suppose that $(F,x)$ contains \raisebox{-.4ex}{\dispg{.6}{rroot3}} as a rooted minor, with branch sets $X\ni x$, $C$, $A_{1}$, $B_{1}$, $A_{2}$, $B_{2}$, where $C$ is adjacent to $X$, $A_{1}$ and $A_{2}$, and $A_{j}$ is adjacent to $B_{j}$ for $j\in[2]$. The connected set $C\cup A_{1}\cup B_{1}\cup A_{2}\cup B_{2}$ does not contain $x$, so it lies in $F_{h}-x$ for some $h\in[2]$. As $C$ is adjacent to $X$ and every neighbor of a vertex of $C$ is in $F_{h}$, the set $C$ is adjacent to $X\cap V(F_{h})$, and $(X\cap V(F_{h}))\cup C$ is connected. Hence the branch sets $(X\cap V(F_{h}))\cup C$, $A_{1}$, $B_{1}$, $A_{2}$, $B_{2}$ give \raisebox{-.4ex}{\dispg{.6}{catobs2}} as a rooted minor of $(F_{h},x)$, which is not possible.

So $(F,x)$ contains none of the three graphs as a rooted minor.
\end{proof}

The following three observations describe the implants of a bulb.

\begin{observation}\label{obs:implant_lock}
Every implant of a bulb ${\bf B}$ whose root is not a base of ${\bf B}$ is a lock.
\end{observation}

 \begin{observation}
 \label{obs:implant_caterpillar} 
Every implant of a bulb ${\bf B}$ whose root is not an up/down-colliding base is a rooted caterpillar.
\end{observation}

We prove \autoref{obs:implant_lock} and \autoref{obs:implant_caterpillar} after \autoref{lem:pole_minors}; the proofs use \autoref{lem:bulb_characterization} and an argument of the proof of \autoref{lem:pole_minors}(c), and the second one also uses \autoref{lem:pole_minors}(a).

\begin{observation}
\label{obs:implant_double_caterpillar}
Every implant of a  bulb ${\bf B}$ is a rooted double caterpillar.
\end{observation}

\begin{proof}
Let $x$ be a non-pole vertex of $\overline{B}$ and let $F={F}_{G}(\overline{B},x)$, which is connected.
By (B1), the poles are the only extremes of $\overline{B}$, so $(F,x)$ contains none of the graphs in
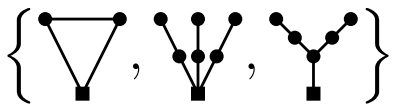
\[\left\{\dispgc{.6}{rroot1},\dispgc{.6}{rroot2},\dispgc{.6}{rroot3}\right\}\]
as a rooted minor. By \autoref{obs:double_caterpillar_minors}, $(F,x)$ is a rooted double caterpillar.
\end{proof}

\begin{figure}[ht]
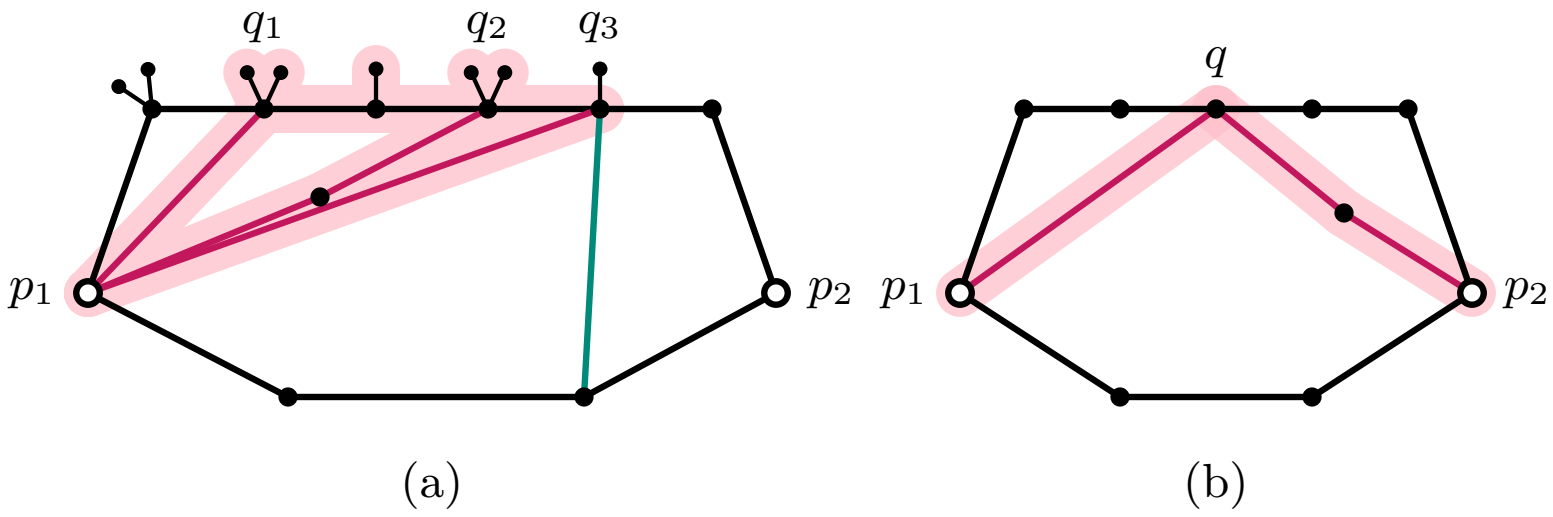

\begin{center}
\pwfigs{\bulbfigscale}{bulbpencils}
\end{center}
\caption{(a) A $p_{1}$-up-pencil (its links are \textcolor{pwPencil}{rose}, and it is shaded in pink) with three links, whose second roots are $q_{1}$, $q_{2}$ and $q_{3}$; so $q_{\rm first}=q_{1}$ and $q_{\rm last}=q_{3}$. It contains the locks on the vertices of $P_{\rm up}$ from $q_{1}$ to the vertex before $q_{3}$, but not the lock on $q_{3}$. The crossing link (\textcolor{pwCross}{teal}) collides with the pencil at $q_{3}$.
(b) A $p_{1}$-up-pencil and a $p_{2}$-up-pencil that collide at $q$.}
\label{fig:bulb_pencils}
\end{figure}

\paragraph{Pencils.} 
Let $i\in[2]$ and assume that ${\bf B}$ has at least one $p_{i}$-up-link. Let ${\bf L}_{1},\ldots,{\bf L}_{r}$ be the $p_{i}$-up-links of ${\bf B}$ (recall that, in case~(i) of the definition of the $p_{i}$-up-lateral link, the $p_{i}$-up-link that ends at the $p_{i}$-up-base is part of the lateral link and is no longer a $p_{i}$-up-link), where ${\bf L}_{h}=(L_{h},p_{i},q_{h})$ for $h\in[r]$, ordered so that
$q_{1},\ldots,q_{r}$ appear in this order in $P_{\rm up}$ starting from $p_{i}$, and let $Q$ be the subpath of $P_{\rm up}$ from $q_{1}$ to $q_{r}$. An internal vertex of $Q$ need not be an endpoint of a link.
The \emph{$p_{i}$-up-pencil} of ${\bf B}$ (see \autoref{fig:bulb_pencils}) is the 3-graph ${\bf P}=(P,p_{i},q_{\rm first},q_{\rm last})$, where $q_{\rm first}=q_{1}$, $q_{\rm last}=q_{r}$, and $P$ is the union of $L_{1},\ldots,L_{r}$, of $Q$, and of the implants of ${\bf B}$ on the vertices of $Q$ other than $q_{r}$ (we do not include the implant on $q_{r}$). These implants are locks, by \autoref{obs:implant_lock}, because no vertex of $Q$ other than $q_{r}$ is a base of ${\bf B}$: the $p_{i}$-up-base is closer to $p_{i}$ than $q_{1}$, and the $p_{3-i}$-up-base is at least as close to $p_{3-i}$ as $q_{r}$. Indeed, every $q_{h}$ is at distance at least two from $p_{i}$ in $P_{\rm up}$ (see the paragraph on up and down links). In case~(ii) of the definition of the $p_{i}$-up-lateral link, the $p_{i}$-up-base is the neighbor of $p_{i}$ in $P_{\rm up}$. In cases~(i) and~(iii), the $p_{i}$-up-base is the vertex at distance two from $p_{i}$ in $P_{\rm up}$, and no $p_{i}$-up-link ends at it: in case~(i), the $p_{i}$-up-link that ends at this vertex is part of the lateral link, and in case~(iii), such a link would give case~(i). The $p_{3-i}$-up-base is at distance at most two from $p_{3-i}$ in $P_{\rm up}$. If $q_{r}$ is the neighbor of $p_{3-i}$ in $P_{\rm up}$, then $q_{r}$ has degree at least three in $B$, as it has two neighbors in $P_{\rm up}$ and is an endpoint of a $p_{i}$-up-chord; so case~(i) does not apply at $p_{3-i}$, case~(ii) applies, and $q_{r}$ is the $p_{3-i}$-up-base.
The \emph{$p_{i}$-down-pencil} of ${\bf B}$ is defined analogously.
The $p_{1}$-up-pencil and the $p_{2}$-up-pencil of ${\bf B}$ \emph{collide} if their graphs have a common vertex.
We  say that a crossing link \emph{collides} with a pencil if their graphs have a common vertex.

If ${\bf B}$ has a $p_{i}$-up/down-pencil ${\bf P}=(P,p_{i},q_{\rm first},q_{\rm last})$, then every crossing link ${\bf L}=(L,q_{\rm up},q_{\rm down})$
is \emph{parallel} to ${\bf P}$, in the sense that the vertex $q_{\rm last}$ is at least as close to $p_{i}$ in $P_{\rm up/down}$ as the vertex $q_{\rm up/down}$; the two vertices may coincide.
Otherwise, $G$ would contain $\obspwpw{4-3-1}$ as a minor.

\begin{observation}
\label{obs:two_pencils}
A bulb ${\bf B}$ has at most two pencils, and, if it has two, they do not have the same pole.
\end{observation}

\begin{proof}
Suppose that two pencils of ${\bf B}$ have the same pole $p_{i}$. Then they are the $p_{i}$-up-pencil and the $p_{i}$-down-pencil, so ${\bf B}$ has a $p_{i}$-up-chord and a $p_{i}$-down-chord, whose non-pole endpoints are at distance at least two from $p_{i}$ in $P_{\rm up}$ and in $P_{\rm down}$, respectively (see the paragraph on up and down links). As $p_{3-i}$ is an extreme of $\overline{B}$, the 1-graph $({F}_{G}(\overline{B},p_{3-i}),p_{3-i})$ contains, as a rooted minor, a path of length two that starts at the root, as each of the three rooted graphs of the definition of extremes contains such a path. The cycle $P_{\rm up}\cup P_{\rm down}$, the two chords and this path give $\obspwpw{8-3-1}$ as a minor of $G$, which is not possible, as $\obspwpw{8-3-1}$ is an obstruction. Hence every pole of ${\bf B}$ is the pole of at most one pencil, and ${\bf B}$ has at most two pencils.
\end{proof}

\begin{figure}[ht]
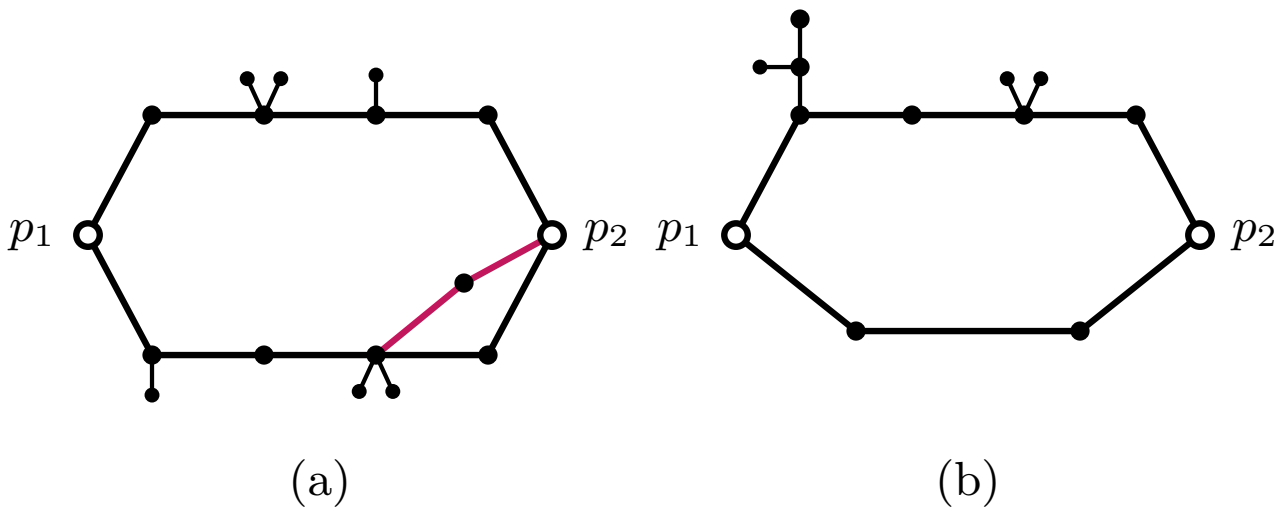

\begin{center}
\pwfigs{\bulbfigscale}{bulblocky}
\end{center}
\caption{(a) The up-path is empty; the down-path is locky but not empty, because the down-chord (\textcolor{pwPencil}{rose}) meets one of its internal vertices.
(b) The up-path is not locky, because the implant on the $p_{1}$-up-base is not a lock; the down-path is empty.}
\label{fig:bulb_locky_empty}
\end{figure}

\paragraph{Locky and empty ${\bf B}$-paths.}
We say that the up/down-path of ${\bf B}=(B,p_1,p_2)$ is \emph{locky} if all implants on its internal vertices are locks. The path is \emph{empty} if, in addition,
none of its internal vertices
 is incident to an edge of the central block of ${\bf B}$ that is not an edge of the path (see \autoref{fig:bulb_locky_empty}).

\paragraph{Doors.}
Let $i\in[2]$ and assume that $P_{\rm up}$ has at least one internal vertex. Let ${\bf L}=(L,p_{i},q)$ be the $p_{i}$-up-lateral link of  ${\bf B}$, so that $q$ is the $p_{i}$-up-base,
and let ${\bf F}=(F,q)$ be the implant of ${\bf B}$ on $q$.
We define the  \emph{$p_{i}$-up-door} of ${\bf B}$ as the 2-graph ${\bf D}=(D,p_{i},q)$, where $D=L\cup F$, and we call $q$ the \emph{base} of ${\bf D}$, except in the following case: if $L$ is a single edge and $F$ has no edge, then ${\bf B}$ has no $p_{i}$-up-door. This happens only if $q$ is an endpoint of an up-chord or of a crossing chord, or $P_{\rm up}$ has at most two internal vertices, all of degree two in $B$ (by case~(ii) of the definition of lateral links); in \autoref{sec:exact_counting}, such an edge is counted as part of a sequence of locks or of a link.  A door is \emph{normal} if ${\bf F}$ is a rooted caterpillar; otherwise, we call it \emph{exceptional}. For an exceptional door,
${\bf F}$ is a strong rooted double caterpillar, by \autoref{obs:implant_double_caterpillar}.

We say that the $p_{1}$-up-door and the $p_{2}$-up-door \emph{collide} if both exist and have a common (up-colliding) base. A door is a \emph{colliding} door if it is colliding with some other door of ${\bf B}$.  By \autoref{obs:implant_caterpillar}, every exceptional door is colliding. The converse is not true: a door can be colliding and normal.
The previous definitions have ``down'' analogs if we exchange up and down. We say that a door \emph{collides} with a crossing link if their graphs have a vertex in common (this vertex is the base of the door).

\begin{figure}[H]
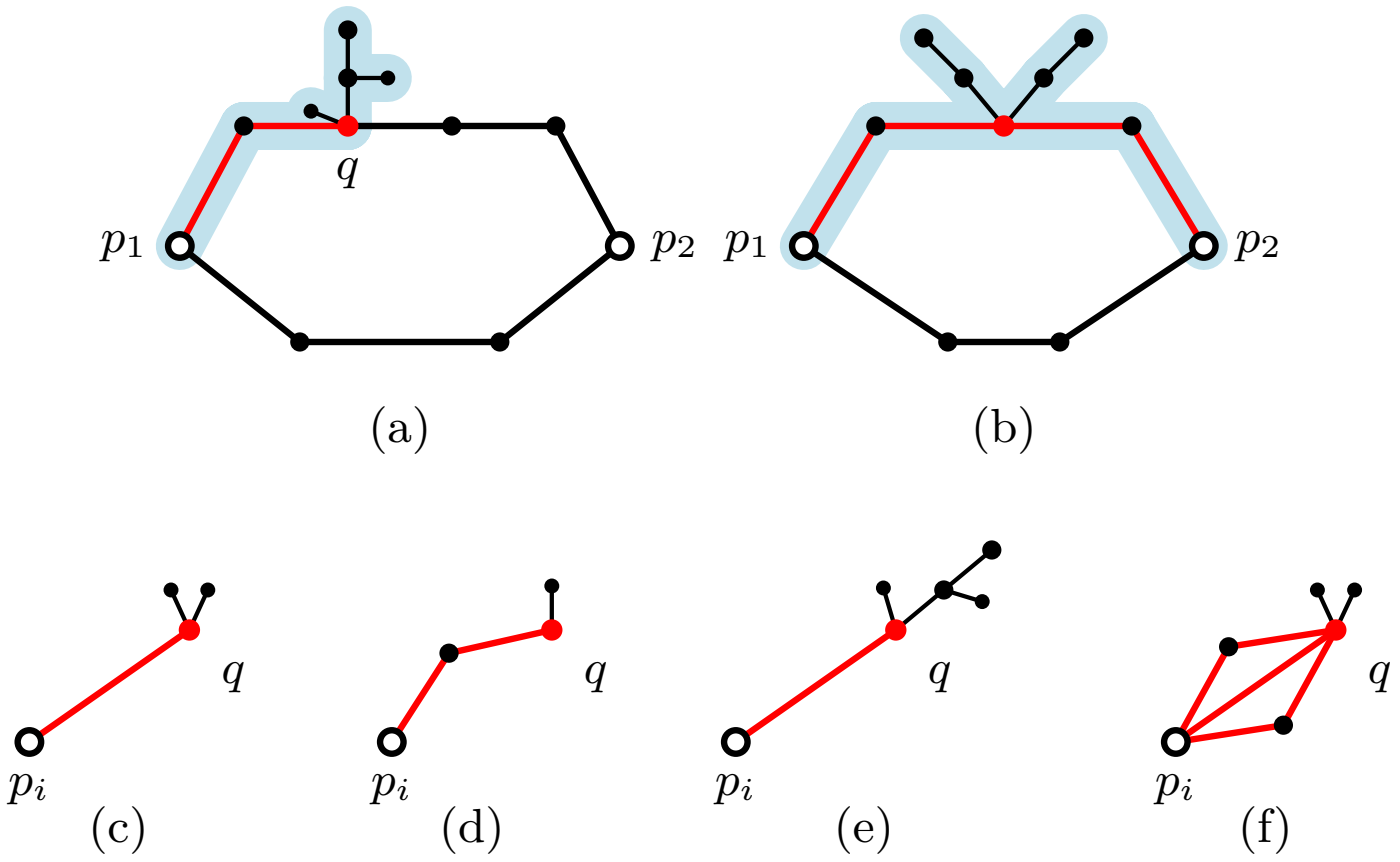

\begin{center}
\pwfigs{\bulbfigscale}{bulbdoors}
\end{center}
\caption{(a) The $p_{1}$-up-door (shaded in light blue, the color of strong doors; the implant on its base is not a lock): the $p_{1}$-up-lateral link (\red{red}) and the implant on the base $q$ (\red{red} vertex); it is a normal door.
(b) Two colliding up-doors; the implant on their common base is a strong rooted double caterpillar, so both doors are exceptional.
(c), (d) The two kinds of trivial doors: an edge and a 1-lock, and a path of length two and a lock.
(e) A strong 1-door.
(f) A strong 2-door. The doors in (c)--(f) are not shaded.}
\label{fig:bulb_doors}
\end{figure}

We distinguish the following types of doors (see \autoref{fig:bulb_doors}). In each case, we assume that ${\bf D}=(D,p,q)$,
where $p$ is a pole of ${\bf B}$, and $D$  arises from a lateral link ${\bf L}=(L,p,q)$ and an implant ${\bf F}=(F,q)$.

\begin{itemize}
\item  \emph{1-door}: when $L$ is a single edge (then ${\bf F}$ has at least one edge).

\item  \emph{Trivial door}: when $L$ is a single edge and ${\bf F}$ is a 1-lock, or $L$ is a single path of length two and ${\bf F}$ is a lock.

\item    \emph{Strong 1-door}: a 1-door that is not trivial, that is, ${\bf F}$ is not a lock.

\item   \emph{2-door}: when $L$ is not a single edge. So every door is a 1-door or a 2-door.

\item  \emph{Strong 2-door}: a 2-door that is not trivial, that is, $L$ is not a single path of length two, or ${\bf F}$ is not a lock.

\item  \emph{Strong door}:  a  strong 1-door or a strong 2-door, that is, a door that is not trivial.
\end{itemize}

\paragraph{Triangles at the poles.}
The following lemma characterizes abstract bulbs by the pathwidth of the graph obtained by adding a triangle at each pole. We use it in the proofs of \autoref{obs:implant_lock}, of \autoref{obs:implant_caterpillar}, and of the three observations at the end of this subsection, and in \autoref{sec:bulbs_converse}.

\begin{lemma}\label{lem:bulb_characterization}
A 2-graph $(B,p_{1},p_{2})$ is an abstract bulb if and only if either $B$ is the graph with the single edge $p_{1}p_{2}$, or the following conditions hold: $B$ is connected, $p_{1}$ and $p_{2}$ are not cut vertices of $B$, $p_{1}$ and $p_{2}$ belong to a common 2-connected block of $B$, and the graph obtained from $B$ by adding, for $i\in[2]$, two new adjacent vertices that are both adjacent to $p_{i}$ has pathwidth at most two.
\end{lemma}

\begin{proof}
For $i\in[2]$, let $T_{i}$ be the triangle formed by $p_{i}$ and the two new vertices adjacent to $p_{i}$, and let $G=B\cup T_{1}\cup T_{2}$. The rooted triangle $(T_{i},p_{i})$ contains \raisebox{-.4ex}{\dispg{.6}{rroot1}} as a rooted minor, and $T_{i}$ is not a caterpillar, as it has a cycle.

Suppose first that $(B,p_{1},p_{2})$ is an abstract bulb. If its block is a bridge, then $B$ is this bridge, that is, the edge $p_{1}p_{2}$. Otherwise, its block is 2-connected and contains $p_{1}$ and $p_{2}$, and $B$ is the union of this block and of graphs that meet it in one vertex other than a pole ((B3) and the definition of extensions); so $B$ is connected and $p_{1}$ and $p_{2}$ are not cut vertices of $B$. The rooted triangle $(T_{i},p_{i})$ is an abstract end: in the graph $H$ formed by $T_{1}$, $T_{2}$ and the edge $p_{1}p_{2}$, which has pathwidth two, the edge $p_{1}p_{2}$ is a block with the two extremes $p_{1}$ and $p_{2}$. This block is not weak, because, for $j\in[2]$, the member of $\Ccal_{H}(p_{j})$ that contains $p_{3-j}$, minus $p_{j}$, is $T_{3-j}$, which is not a caterpillar. So it is the block of a bulb, and the end at $p_{i}$ is $T_{i}$. By \autoref{lem:gluing} with $k=1$, applied to $(T_{1},p_{1})$, $(B,p_{1},p_{2})$ and $(T_{2},p_{2})$ (the ends are not caterpillars), $G\in\Ccal^{(1)}$, so $\pw(G)\leq 2$.

Conversely, if $B$ is the edge $p_{1}p_{2}$, then $G$ is the graph of the previous paragraph, in which $(B,p_{1},p_{2})$ is a bulb. Otherwise, assume that the conditions hold, and let $\overline{B}$ be the 2-connected block of $B$ that contains $p_{1}$ and $p_{2}$. The graph $G$ is connected and $\pw(G)\leq2$, so $G\in\Ccal$. As $T_{1}$ and $T_{2}$ meet $B$ in one vertex each, $\overline{B}$ is a block of $G$.
As $p_{i}$ is not a cut vertex of $B$, the members of $\Ccal_{G}(p_{i})$ are $T_{i}$ and the graph $M_{i}$ induced by $V(B)\cup V(T_{3-i})$. So ${F}_{G}(\overline{B},p_{i})=T_{i}$, and $p_{i}$ is an extreme of $\overline{B}$. By \autoref{lem:block_two_poles}, $\overline{B}$ has no other extreme, so it is an internal block with extremes $p_{1}$ and $p_{2}$ (B1). The member of $\Ccal_{G}(p_{i})$ that contains $p_{3-i}$ is $M_{i}$, and $M_{i}-p_{i}$ contains $T_{3-i}$, so it is not a caterpillar, and $\overline{B}$ is not weak (B2).
Let $v\in V(\overline{B})\setminus\{p_{1},p_{2}\}$. As $\overline{B}$ is 2-connected, $\overline{B}-v$ is connected, so the members of $\Ccal_{G}(v)$ that meet $\overline{B}$ only in $v$ contain neither $p_{1}$ nor $p_{2}$, hence they are subgraphs of $B$. Conversely, every connected component $K$ of $B-V(\overline{B})$ has neighbors in exactly one vertex $v$ of $\overline{B}$, as $\overline{B}$ is a block of $B$, and $v$ is not a pole, as $p_{1}$ and $p_{2}$ are not cut vertices of $B$; so $K$ is contained in ${F}_{G}(\overline{B},v)$. As $\overline{B}$ contains every edge of $B$ between two of its vertices, $B$ is the $(p_{1},p_{2})$-extension of $\overline{B}$ (B3).
So $(B,p_{1},p_{2})$ is a bulb of $G$, and $G\in\Dcal$; hence $(B,p_{1},p_{2})$ is an abstract bulb.
\end{proof}

For a 2-graph $(B,p_{1},p_{2})$, we denote by $B^{\triangle}$ the graph obtained from $B$ by adding, for $i\in[2]$, two new adjacent vertices that are both adjacent to $p_{i}$, as in \autoref{lem:bulb_characterization}.
Let $H$ be a graph obtained from a subgraph of $B$ that contains $p_{1}$ and $p_{2}$ by contracting edges, in such a way that $p_{1}$ and $p_{2}$ are not contracted into the same vertex, and denote again by $p_{1}$ and $p_{2}$ the vertices of $H$ into which they are contracted. Then $H^{\triangle}$, defined for the 2-graph $(H,p_{1},p_{2})$, is a minor of $B^{\triangle}$.

\paragraph{Strong doors and pencils at the poles.}
We say that a strong door ${\bf D}=(D,p_{i},q)$ \emph{stays at} $p_{i}$ if its lateral link is of case~(i), or if ${\bf D}$ does not collide with the door at the other pole of its ${\bf B}$-path.
A strong door that does not stay at its pole collides with the door at the other pole, and its lateral link is an edge or a path of length two. Such a door is strong only because of the implant on the common base, and this implant is also part of the door at the other pole (see \autoref{fig:bulb_doors}(b)).

For two vertices $u$ and $v$ of a ${\bf B}$-path $P$, we denote by $P[u,v]$ the subpath of $P$ from $u$ to $v$.

\begin{figure}[ht]
\begin{center}
\begin{tikzpicture}[scale=0.62,
  v/.style={pwv},
  pl/.style={pwpole},
  lab/.style={font=\scriptsize}]
\newcommand{\poles}{\node[pl] (p1) at (0,0) {}; \node[pl] (p2) at (3,0) {};
  \node[lab,below] at (p1) {$p_{1}$}; \node[lab,below] at (p2) {$p_{2}$};}
\begin{scope}[shift={(0,0)}]\poles
  \node[v] (q) at (1.5,0) {}; \node[v] (a) at (0.75,0.8) {};
  \node[lab,below] at (q) {$q$}; \node[lab,above] at (a) {$a$};
  \draw (p1)--(a)--(q)--(p2) (p1)--(q);
  \node at (1.5,-1.4) {(T)};
\end{scope}
\begin{scope}[shift={(4.5,0)}]\poles
  \node[v] (q) at (0.75,0) {}; \node[v] (y) at (1.5,0) {}; \node[v] (x) at (2.25,0) {};
  \node[v] (c) at (0.75,0.8) {}; \node[v] (d) at (0.75,1.6) {};
  \node[lab,below] at (q) {$q$}; \node[lab,below] at (y) {$y$}; \node[lab,below] at (x) {$x$};
  \node[lab,right] at (c) {$c$}; \node[lab,right] at (d) {$d$};
  \draw (p1)--(q)--(y)--(x)--(p2) (q)--(c)--(d);
  \node at (1.5,-1.4) {(D2)};
\end{scope}
\begin{scope}[shift={(9,0)}]\poles
  \node[v] (q) at (1,0) {}; \node[v] (x) at (2,0) {};
  \node[v] (c) at (1,0.8) {}; \node[v] (d) at (1,1.6) {}; \node[v] (l) at (2,0.8) {};
  \node[lab,below] at (q) {$q$}; \node[lab,below] at (x) {$x$};
  \node[lab,right] at (c) {$c$}; \node[lab,right] at (d) {$d$}; \node[lab,right] at (l) {$\ell$};
  \draw (p1)--(q)--(x)--(p2) (q)--(c)--(d) (x)--(l);
  \node at (1.5,-1.4) {(DL)};
\end{scope}
\begin{scope}[shift={(13.5,0)}]\poles
  \node[v] (q) at (1,0) {}; \node[v] (x) at (2,0) {};
  \node[v] (c) at (1,0.8) {}; \node[v] (d) at (1,1.6) {};
  \node[lab,above left] at (q) {$q$}; \node[lab,above right] at (x) {$x$};
  \node[lab,right] at (c) {$c$}; \node[lab,right] at (d) {$d$};
  \draw (p1)--(q)--(x)--(p2) (q)--(c)--(d);
  \draw[dashed] (x)--(2,-0.9);
  \node at (1.5,-1.4) {(DC)};
\end{scope}
\begin{scope}[shift={(-1.5,-4)}]\poles
  \node[v] (q) at (1.5,0) {}; \node[v] (a) at (0.75,0.8) {}; \node[v] (b) at (2.25,0.8) {};
  \node[lab,below] at (q) {$q$}; \node[lab,above] at (a) {$a$}; \node[lab,above] at (b) {$b$};
  \draw (p1)--(a)--(q)--(b)--(p2) (p1)--(q)--(p2);
  \node at (1.5,-1.4) {(TT)};
\end{scope}
\begin{scope}[shift={(2.5,-4)}]\poles
  \node[v] (q) at (1,0) {}; \node[v] (r) at (2,0) {}; \node[v] (a) at (0.5,0.8) {};
  \node[v] (e) at (2,0.8) {}; \node[v] (f) at (2,1.6) {};
  \node[lab,below] at (q) {$q$}; \node[lab,below] at (r) {$r$}; \node[lab,above] at (a) {$a$};
  \node[lab,right] at (e) {$c'$}; \node[lab,right] at (f) {$d'$};
  \draw (p1)--(a)--(q)--(r)--(p2) (p1)--(q) (r)--(e)--(f);
  \node at (1.5,-1.4) {(TD)};
\end{scope}
\begin{scope}[shift={(6.5,-4)}]\poles
  \node[v] (q) at (1.5,0) {}; \node[v] (c) at (1.1,0.8) {}; \node[v] (d) at (1.1,1.6) {};
  \node[v] (e) at (1.9,0.8) {}; \node[v] (f) at (1.9,1.6) {};
  \node[lab,below] at (q) {$q$}; \node[lab,left] at (c) {$c$}; \node[lab,left] at (d) {$d$};
  \node[lab,right] at (e) {$c'$}; \node[lab,right] at (f) {$d'$};
  \draw (p1)--(q)--(p2) (q)--(c)--(d) (q)--(e)--(f);
  \node at (1.5,-1.4) {(Y)};
\end{scope}
\begin{scope}[shift={(10.5,-4)}]\poles
  \node[v] (d) at (1.5,0.8) {}; \node[lab,above] at (d) {$d$};
  \draw (p1)--(d)--(p2) (p1)--(p2);
  \node at (1.5,-1.4) {(C)};
\end{scope}
\begin{scope}[shift={(14.5,-4)}]\poles
  \node[v] (s) at (1.5,0) {}; \node[v] (g) at (1.5,0.8) {}; \node[v] (h) at (1.5,1.6) {};
  \node[lab,below] at (s) {$s$}; \node[lab,right] at (g) {$g$}; \node[lab,right] at (h) {$h$};
  \draw (p1)--(s)--(p2) (s)--(g)--(h);
  \node at (1.5,-1.4) {(S)};
\end{scope}
\end{tikzpicture}
\end{center}
\caption{The 2-graphs used in the proofs of \autoref{obs:implant_caterpillar}, \autoref{obs:doors_at_a_pole}, \autoref{obs:doors_at_both_poles}, \autoref{obs:three_bulb_implants} and \autoref{obs:two_paths_doors}(b); the left pole is $p_{1}$ and the right pole is $p_{2}$. The first four correspond to the cases of \autoref{lem:pole_minors}(c). In (DC), the dashed edge is not part of the 2-graph: it joins $x$ to an internal vertex of the other ${\bf B}$-path.}
\label{fig:pole_minors}
\end{figure}
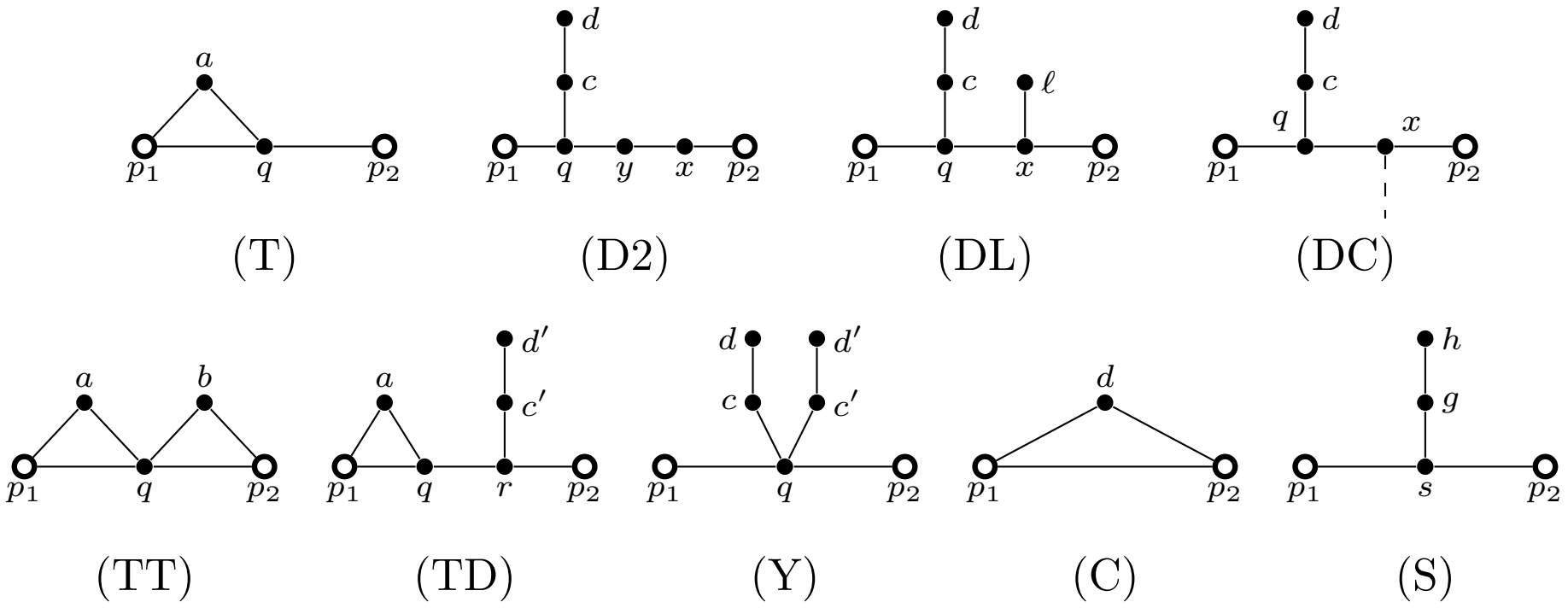

The next lemma describes the central block near a pole $p_{1}$ when ${\bf B}$ has a $p_{1}$-up-pencil or a strong $p_{1}$-up-door that stays at $p_{1}$: one of the conditions (T), (D2), (DL) and (DC) holds, and the first row of \autoref{fig:pole_minors} shows the corresponding 2-graphs.
Parts (a) and (b) are used in the proof of part (c). The lemma is used in the proofs of \autoref{obs:implant_caterpillar}, \autoref{obs:doors_at_a_pole} and \autoref{obs:doors_at_both_poles}, and the proof of \autoref{obs:implant_lock} repeats an argument of the proof of part~(c).

\begin{lemma}\label{lem:pole_minors}
Suppose that $P_{\rm up}$ has an internal vertex, and, for $i\in[2]$, let $q_{i}$ be the $p_{i}$-up-base of ${\bf B}$.
\begin{enumerate}[label=(\alph*)]
\item If $q_{1}\neq q_{2}$ and $q_{1}$ has degree at least three in $B$, then $q_{2}$ is an internal vertex of $P_{\rm up}[q_{1},p_{2}]$.
\item If the $p_{1}$-up-lateral link is of case~(ii) or~(iii), then every $p_{1}$-up-chord is contained in the $p_{1}$-up-pencil, and if, moreover, the $p_{1}$-up-door is strong, then the implant on $q_{1}$ contains a path $q_{1}cd$.
\item If ${\bf B}$ has a $p_{1}$-up-pencil or a strong $p_{1}$-up-door that stays at $p_{1}$, then $P_{\rm up}$ has an internal vertex $q$ such that no internal vertex of $P_{\rm up}[p_{1},q]$ is an endpoint of a crossing chord, and one of the following holds.
\begin{itemize}
\item[(T)] ${\bf B}$ has a $p_{1}$-up-chord with endpoints $p_{1}$ and $q$.
\item[(D)] $P_{\rm up}[p_{1},q]$ is the $p_{1}$-up-lateral link, the implant on $q$ contains a path $qcd$, and one of the following holds.
\begin{itemize}
\item[(D2)] $P_{\rm up}[q,p_{2}]$ has length at least three.
\item[(DL)] $P_{\rm up}[q,p_{2}]$ is a path $qxp_{2}$, and the implant on $x$ has an edge.
\item[(DC)] $P_{\rm up}[q,p_{2}]$ is a path $qxp_{2}$, and $x$ is an endpoint of a crossing chord.
\end{itemize}
\end{itemize}
\end{enumerate}
The same holds if we exchange up and down, or $p_{1}$ and $p_{2}$.
\end{lemma}

\begin{proof}
(a) For $i\in[2]$, in each of the cases (i)--(iii) of the definition of the $p_{i}$-up-lateral link, the subpath of $P_{\rm up}$ between $p_{i}$ and $q_{i}$ has length at most two, and its internal vertex, if any, has degree two in $B$. Suppose that $q_{2}$ is not an internal vertex of $P_{\rm up}[q_{1},p_{2}]$. As $q_{2}\neq q_{1}$, the vertex $q_{2}$ is then the internal vertex of $P_{\rm up}[p_{1},q_{1}]$, and $q_{1}$ is the internal vertex of $P_{\rm up}[q_{2},p_{2}]$. So $q_{1}$ has degree two in $B$, a contradiction.

(b) In cases (ii) and (iii), every $p_{1}$-up-chord is contained in a $p_{1}$-up-link, and so in the $p_{1}$-up-pencil. The $p_{1}$-up-lateral link is a single path, so, by the definitions of strong 1-doors and of strong 2-doors, if the $p_{1}$-up-door is strong, then the implant on $q_{1}$ is not a lock. This implant is a tree, by \autoref{obs:implant_double_caterpillar}, and the locks are the stars rooted at their center; so it contains a path $q_{1}cd$.

(c) If ${\bf B}$ has a $p_{1}$-up-pencil, let $q$ be its vertex $q_{\rm last}$. Then (T) holds, and no internal vertex of $P_{\rm up}[p_{1},q]$ is an endpoint of a crossing chord, as every crossing link is parallel to the pencil.
If the $p_{1}$-up-lateral link is of case~(i), let $q=q_{1}$. Then (T) holds, as the lateral link contains a $p_{1}$-up-chord with endpoints $p_{1}$ and $q$, and the internal vertex of $P_{\rm up}[p_{1},q]$ has degree two in $B$, so it is not an endpoint of a chord.

Otherwise, the $p_{1}$-up-lateral link is of case~(ii) or~(iii) and ${\bf B}$ has no $p_{1}$-up-pencil, so, by~(b), ${\bf B}$ has no $p_{1}$-up-chord. So ${\bf B}$ has a strong $p_{1}$-up-door ${\bf D}$ that stays at $p_{1}$, and, by~(b), the implant on $q_{1}$ contains a path $q_{1}cd$. Let $q=q_{1}$. Then $P_{\rm up}[p_{1},q]$ is the $p_{1}$-up-lateral link, its internal vertex, if any, has degree two in $B$, and $q$ has degree at least three in $B$.
If $q_{2}=q$, then the $p_{2}$-up-door exists, as it contains the implant on $q$, which has an edge, and ${\bf D}$ collides with it, a contradiction. So $q_{2}\neq q$, and, by~(a), $q_{2}$ is an internal vertex of $P_{\rm up}[q,p_{2}]$.
If the $p_{2}$-up-lateral link is of case~(i) or~(iii), then $P_{\rm up}[q_{2},p_{2}]$ has length two, so $P_{\rm up}[q,p_{2}]$ has length at least three, and (D2) holds. (D2) also holds if $P_{\rm up}[q,p_{2}]$ has length at least three.
Otherwise, $P_{\rm up}[q,p_{2}]$ is the path $qxp_{2}$ with $x=q_{2}$, and the $p_{2}$-up-lateral link is of case~(ii). As $q$ and $x$ are internal vertices of $P_{\rm up}$ and $q$ has degree at least three in $B$, the second and the third condition of case~(ii) do not hold. As case~(ii) applies, $x$ has degree at least three in $B$. Let $w$ be a neighbor of $x$ other than $q$ and $p_{2}$.
If $w\notin V(\overline{B})$, then $xw$ is an edge of the implant on $x$, and (DL) holds.
Otherwise, $xw$ is an edge of $\overline{B}$ that is not in the cycle $P_{\rm up}\cup P_{\rm down}$, so it is an edge of a chord with endpoint $x$; indeed, if $w$ is not in this cycle, then $w$ is the middle vertex of a chord of length two (paragraph on completeness). This chord is not horizontal and it is not a down-chord, as $x$ is an internal vertex of $P_{\rm up}$. It is not an up-chord either: by Fact~2, its other endpoint would be $p_{1}$ or $p_{2}$; but ${\bf B}$ has no $p_{1}$-up-chord, and if $x$ were the endpoint of a $p_{2}$-up-chord, then $P_{\rm up}[x,p_{2}]$ would have length at least two (paragraph on up and down links). So it is a crossing chord, and (DC) holds.
\end{proof}

In the proofs of \autoref{obs:implant_lock} and \autoref{obs:implant_caterpillar} below, and in the proofs of the next three observations, we use \autoref{lem:bulb_characterization} as follows. As ${\bf B}$ is a bulb of a graph of $\Dcal$, the 2-graph $(B,p_{1},p_{2})$ is an abstract bulb, so $\pw(B^{\triangle})\leq 2$, and $B^{\triangle}$ contains no graph of ${\bf obs}({\cal G})$ as a minor. In each proof, we assume that the statement does not hold, and we find a graph $H$, obtained from a subgraph of $B$ by contracting edges as above, such that $H^{\triangle}$ contains a graph of ${\bf obs}({\cal G})$ as a minor, a contradiction. In the proofs of the three observations, the graph $H$ is the union of two of the 2-graphs of \autoref{fig:pole_minors}, glued at their poles, and possibly of one more edge between them. In all these proofs, the statement that $H^{\triangle}$ contains a given graph of ${\bf obs}({\cal G})$ as a minor was verified by computer (see \autoref{sec:computer_checks}).

\begin{proof}[Proof of \autoref{obs:implant_lock}] 
Let $x$ be a non-pole vertex of the cycle $P_{\rm up}\cup P_{\rm down}$ that is not a base of ${\bf B}$, and let ${\bf F}=(F,x)$ be the implant on $x$. Exchanging the names of the ${\bf B}$-paths if necessary, we may assume that $x$ is an internal vertex of $P_{\rm up}$.
By (B1), $x$ is not an extreme of $\overline{B}$, so $F$ is a caterpillar, by \autoref{obs:non_apex_member}. Suppose that ${\bf F}$ is not a lock. The graph $F$ is connected. If no neighbor of $x$ in $F$ had another neighbor in $F$, then $F$ would be a star with center $x$ (possibly without edges); its rooted minors would be stars rooted at their center, so ${\bf F}$ would contain neither \raisebox{.6ex}{\dispg{.1}{catobs}} nor \raisebox{-.4ex}{\dispg{.6}{rroot1}} as a rooted minor, and it would be a lock. So $x$ has a neighbor $c$ in $F$ that has a neighbor $d\neq x$ in $F$, and $F$ contains the path $xcd$. In particular, $x$ has a neighbor in $F$, which is not in $\overline{B}$, so $x$ has degree at least three in $B$.

We show that, for $i\in[2]$, the path $P_{\rm up}[p_{i},x]$ has length at least two, and that, if it is a path $p_{i}a_{i}x$, one of the following holds.
\begin{itemize}
\item[(L)] The implant on $a_{i}$ has an edge.
\item[(C)] $a_{i}$ is an endpoint of a crossing chord.
\item[(U)] ${\bf B}$ has a $p_{3-i}$-up-chord with endpoints $p_{3-i}$ and $a_{i}$.
\end{itemize}
By symmetry, we may assume that $i=1$. Let $a$ be the neighbor of $p_{1}$ in $P_{\rm up}$. If $a=x$, then the $p_{1}$-up-lateral link is not of case~(i), because $x$ has degree at least three in $B$, so it is of case~(ii), and $x$ is the $p_{1}$-up-base, a contradiction.
Suppose now that $P_{\rm up}[p_{1},x]$ is the path $p_{1}ax$. If the $p_{1}$-up-lateral link is of case~(i) or~(iii), then the $p_{1}$-up-base is the vertex of $P_{\rm up}$ at distance two from $p_{1}$, that is, $x$, a contradiction. So the $p_{1}$-up-lateral link is of case~(ii). As $x$ is an internal vertex of $P_{\rm up}$ of degree at least three in $B$, this means that $a$ has degree at least three in $B$. Let $w$ be a neighbor of $a$ other than $p_{1}$ and $x$. As in the proof of \autoref{lem:pole_minors}(c), $w$ is in the implant on $a$, which gives (L), or $aw$ is an edge of a chord with endpoint $a$ that is a crossing chord, which gives (C), or an up-chord. In the last case, by Fact~2, the other endpoint of the chord is a pole. It is not $p_{1}$, as $P_{\rm up}[p_{1},a]$ has length one (paragraph on up and down links), so it is $p_{2}$, and (U) holds.

For $i\in[2]$, we say that the side of $x$ toward $p_{i}$ is of type (P) if $P_{\rm up}[p_{i},x]$ has length at least three, and of type (L), (C) or (U) if $P_{\rm up}[p_{i},x]$ is a path $p_{i}a_{i}x$ and the corresponding condition holds; if several conditions hold, we choose one of them. The two sides are not both of type (U). Otherwise, $a_{2}$ is the non-pole endpoint of a $p_{1}$-up-chord and $a_{1}$ is the non-pole endpoint of a $p_{2}$-up-chord, so $a_{2}$ is at least as close to $p_{1}$ in $P_{\rm up}$ as $a_{1}$ (paragraph after the facts on chords); but $a_{1}$ is the neighbor of $p_{1}$ in $P_{\rm up}$, and $a_{2}\neq a_{1}$, as $x$ lies between them.
We keep $P_{\rm up}$, $P_{\rm down}$, the path $xcd$ and, for each side of type (L), (C) or (U), an edge of the implant on $a_{i}$, a crossing chord with endpoint $a_{i}$, or a $p_{3-i}$-up-chord with endpoints $p_{3-i}$ and $a_{i}$, respectively. We contract each side of type (P) to a path of length three, and each chord that we keep to an edge. If we keep no crossing chord, we contract $P_{\rm down}$ to the edge $p_{1}p_{2}$. Otherwise, the other endpoints of the crossing chords that we keep are internal vertices of $P_{\rm down}$, and we contract $P_{\rm down}$ to a path $p_{1}zp_{2}$, where $z$ is the vertex into which these endpoints are contracted.
For the graph $H$ that we obtain, $H^{\triangle}$ contains, as a minor, the graph of ${\bf obs}({\cal G})$ shown below the types of the two sides (in either order), a contradiction.
\[
{\renewcommand{\arraystretch}{1.4}
\begin{array}{cccccc}
\text{(P), (P)} & \text{(P), (L)} & \text{(L), (L)} & \text{(P) or (L), (C) or (U)} & \text{(C), (C)} & \text{(C), (U)}\\
\obspwpw{13-3-4} & \obspwpw{13-3-3} & \obspwpw{13-3-2} & \obspwpw{12-3-1} & \obspwpw{8-3-1} & \obspwpw{8-2-4}
\end{array}}
\]
\end{proof}







\begin{proof}[Proof of \autoref{obs:implant_caterpillar}]
Let $q$ be a non-pole vertex of $\overline{B}$ whose implant ${\bf F}=(F,q)$ is not a rooted caterpillar.
By \autoref{obs:implant_lock}, $q$ is a base of ${\bf B}$. Exchanging the names of the poles and of the ${\bf B}$-paths if necessary, we may assume that $q$ is the $p_{1}$-up-base, and we denote by $q_{2}$ the $p_{2}$-up-base.
By (B1), $q$ is not an extreme of $\overline{B}$, so $F$ is a caterpillar, by \autoref{obs:non_apex_member}. As $F$ is a tree and ${\bf F}$ is not a rooted caterpillar, ${\bf F}$ contains \raisebox{-.4ex}{\dispg{.6}{catobs2}} as a rooted minor. In particular, $q$ has a neighbor in $F$, which is not in $\overline{B}$, so $q$ has degree at least three in $B$.
Suppose that $q$ is not an up-colliding base, that is, $q_{2}\neq q$. By \autoref{lem:pole_minors}(a), $q_{2}$ is an internal vertex of $P_{\rm up}[q,p_{2}]$. We show that one of the following holds.
\begin{itemize}
\item[(D2)] $P_{\rm up}[q,p_{2}]$ has length at least three.
\item[(DL)] $P_{\rm up}[q,p_{2}]$ is a path $qxp_{2}$, and the implant on $x$ has an edge.
\item[(DC)] $P_{\rm up}[q,p_{2}]$ is a path $qxp_{2}$, and $x$ is an endpoint of a crossing chord.
\item[(U)] $P_{\rm up}[q,p_{2}]$ is a path $qxp_{2}$, and ${\bf B}$ has a $p_{1}$-up-chord with endpoints $p_{1}$ and $x$.
\end{itemize}
If the $p_{2}$-up-lateral link is of case~(i) or~(iii), then $P_{\rm up}[q_{2},p_{2}]$ has length two, so $P_{\rm up}[q,p_{2}]$ has length at least three, and (D2) holds. Otherwise, $q_{2}$ is the neighbor of $p_{2}$ in $P_{\rm up}$, and (D2) holds or $P_{\rm up}[q,p_{2}]$ is the path $qxp_{2}$ with $x=q_{2}$. In the second case, the $p_{2}$-up-lateral link is of case~(ii), and, as in the proof of \autoref{lem:pole_minors}(c), $x$ has degree at least three in $B$, and a neighbor $w$ of $x$ other than $q$ and $p_{2}$ is in the implant on $x$, which gives (DL), or $xw$ is an edge of a chord with endpoint $x$ that is a crossing chord, which gives (DC), or an up-chord. In the last case, by Fact~2, the other endpoint of the chord is $p_{1}$, as $P_{\rm up}[x,p_{2}]$ has length one (paragraph on up and down links), and (U) holds.

We keep $P_{\rm up}$, $P_{\rm down}$ and the implant on $q$, which we replace by its rooted minor \raisebox{-.4ex}{\dispg{.6}{catobs2}}, formed by two paths $qcd$ and $qc'd'$, and, in the cases (DL), (DC) and (U), an edge of the implant on $x$, a crossing chord with endpoint $x$, and a $p_{1}$-up-chord with endpoints $p_{1}$ and $x$, respectively. We contract $P_{\rm up}[p_{1},q]$ to an edge, in (D2) $P_{\rm up}[q,p_{2}]$ to a path of length three, and in (DC) and (U) the chord to an edge. We contract $P_{\rm down}$ to the edge $p_{1}p_{2}$, except in (DC), where we contract it to a path $p_{1}zp_{2}$ whose middle vertex $z$ is the other endpoint of the crossing chord. In (D2), (DL) and (DC), the 2-graph formed by $P_{\rm up}$, the paths at $q$ and, in (DL), the edge of the implant on $x$ is the 2-graph of \autoref{fig:pole_minors} with the same name, with the path $qc'd'$ added. For the graph $H$ that we obtain, $H^{\triangle}$ contains, as a minor, the graph of ${\bf obs}({\cal G})$ shown below the name of the case, a contradiction.
\[
{\renewcommand{\arraystretch}{1.4}
\begin{array}{cccc}
\text{(D2)} & \text{(DL)} & \text{(DC)} & \text{(U)}\\
\obspwpw{13-3-6} & \obspwpw{13-3-5} & \obspwpw{12-3-1} & \obspwpw{12-3-1}
\end{array}}
\]
\end{proof}

\begin{observation}
\label{obs:doors_at_a_pole}
Let $i\in[2]$. If ${\bf B}$ has a $p_{i}$-up-pencil or a strong $p_{i}$-up-door that stays at $p_{i}$, then ${\bf B}$ has no $p_{i}$-down-pencil and no strong $p_{i}$-down-door that stays at $p_{i}$.
\end{observation}

\begin{proof}
By symmetry, we may assume that $i=1$. Suppose that ${\bf B}$ has a $p_{1}$-up-pencil or a strong $p_{1}$-up-door that stays at $p_{1}$, and a $p_{1}$-down-pencil or a strong $p_{1}$-down-door that stays at $p_{1}$. We apply \autoref{lem:pole_minors}(c) to $P_{\rm up}$ and to $P_{\rm down}$; we denote by $q_{\rm up}$ and $q_{\rm down}$ the vertices $q$ that it gives, and by $x_{\rm up}$ and $x_{\rm down}$ the vertices $x$ in the cases (DL) and (DC).
For $P_{\rm up}$, we keep the following subgraphs, and we contract edges so that we obtain a 2-graph $(H_{\rm up},p_{1},p_{2})$ that is the 2-graph of \autoref{fig:pole_minors} with the name of the case of \autoref{lem:pole_minors}(c) that holds for $P_{\rm up}$ (if several cases hold, we choose one, and we say that $P_{\rm up}$ is of this case).
\begin{itemize}
\item[(T)] $P_{\rm up}$ and a $p_{1}$-up-chord with endpoints $p_{1}$ and $q_{\rm up}$. We contract $P_{\rm up}[p_{1},q_{\rm up}]$, which has length at least two (paragraph on up and down links), to a path of length two, the chord to an edge, and $P_{\rm up}[q_{\rm up},p_{2}]$ to an edge.
\item[(D2)] $P_{\rm up}$ and the path $q_{\rm up}cd$. We contract $P_{\rm up}[p_{1},q_{\rm up}]$ to an edge, and $P_{\rm up}[q_{\rm up},p_{2}]$ to a path of length three.
\item[(DL)] $P_{\rm up}$, the path $q_{\rm up}cd$ and an edge of the implant on $x_{\rm up}$. We contract $P_{\rm up}[p_{1},q_{\rm up}]$ to an edge.
\item[(DC)] $P_{\rm up}$, the path $q_{\rm up}cd$ and a crossing chord with endpoint $x_{\rm up}$. We contract $P_{\rm up}[p_{1},q_{\rm up}]$ and the crossing chord to edges; the edge obtained from the crossing chord joins $x_{\rm up}$ to a vertex of $P_{\rm down}$, and it is not an edge of $H_{\rm up}$.
\end{itemize}
We do the same for $P_{\rm down}$. The subgraphs kept for $P_{\rm up}$ and for $P_{\rm down}$ have only $p_{1}$ and $p_{2}$ in common, apart from the crossing chords of case (DC). So $H$ is the union of $H_{\rm up}$ and $H_{\rm down}$, glued at $p_{1}$ and $p_{2}$, and, if $P_{\rm up}$ or $P_{\rm down}$ is of case (DC), of an edge between them.

Suppose that $P_{\rm up}$ is of case (DC), and let $z$ be the endpoint in $P_{\rm down}$ of the crossing chord with endpoint $x_{\rm up}$. By \autoref{lem:pole_minors}(c), $z$ is not an internal vertex of $P_{\rm down}[p_{1},q_{\rm down}]$, so it is a vertex of $P_{\rm down}[q_{\rm down},p_{2}]$ other than $p_{2}$.
\begin{itemize}
\item If $z=q_{\rm down}$ and $P_{\rm down}$ is not of case (DC), the edge joins $x_{\rm up}$ to the vertex $q$ of $H_{\rm down}$.
\item If $z\neq q_{\rm down}$ and $P_{\rm down}$ is of case (T), we contract $P_{\rm down}[q_{\rm down},z]$ to the single vertex $q_{\rm down}$ and $P_{\rm down}[z,p_{2}]$ to an edge. Again, the edge joins $x_{\rm up}$ to the vertex $q$ of $H_{\rm down}$.
\item If $z\neq q_{\rm down}$ and $P_{\rm down}$ is of case (D2), (DL) or (DC), we keep only $P_{\rm down}$ and the path $q_{\rm down}cd$, and we contract $P_{\rm down}[p_{1},q_{\rm down}]$, $P_{\rm down}[q_{\rm down},z]$ and $P_{\rm down}[z,p_{2}]$ to edges. Then $H_{\rm down}$ is the 2-graph (DC), and the edge joins the vertices $x$ of the two copies of (DC).
\item If $z=q_{\rm down}$ and $P_{\rm down}$ is of case (DC), let $z'$ be the endpoint in $P_{\rm up}$ of the crossing chord with endpoint $x_{\rm down}$. In the same way, $z'$ is $q_{\rm up}$ or $x_{\rm up}$. If $z'=q_{\rm up}$, then the crossing link that contains the chord with endpoints $x_{\rm up}$ and $q_{\rm down}$ and the crossing link that contains the chord with endpoints $q_{\rm up}$ and $x_{\rm down}$ are not parallel, a contradiction. So $z'=x_{\rm up}$, and we use the crossing chord with endpoints $x_{\rm down}$ and $x_{\rm up}$ instead: the edge joins the vertices $x$ of the two copies of (DC).
\end{itemize}
So, up to exchanging up and down, $H$ is one of the graphs below, and $H^{\triangle}$ contains the graph of ${\bf obs}({\cal G})$ that is shown. On the left, $H_{\rm up}$ and $H_{\rm down}$ are given by the row and by the column, and there is no edge between them. On the right, $H_{\rm up}$ is (DC), $H_{\rm down}$ is given by the column, and the edge joins the vertex $x$ of $H_{\rm up}$ to the vertex $q$ of $H_{\rm down}$ in the first three columns, and to the vertex $x$ of $H_{\rm down}$ in the last one.
\[
{\renewcommand{\arraystretch}{2.6}






\begin{array}{c|ccc}
 & \text{(T)} & \text{(D2)} & \text{(DL)}\\\hline
\text{(T)} & \obspwpw{8-3-1} & \obspwpw{11-2-2} & \obspwpw{11-2-1}\\
\text{(D2)} & & \obspwpw{15-1-3} & \obspwpw{15-1-2}\\
\text{(DL)} & & & \obspwpw{15-1-1}
\end{array}
\qquad\qquad
\begin{array}{c|cccc}
 & \text{(T)} & \text{(D2)} & \text{(DL)} & \text{(DC)}\\\hline
\text{(DC)} & \obspwpw{8-3-1} & \obspwpw{14-2-5} & \obspwpw{14-2-4} & \obspwpw{11-2-1}
\end{array}}
\]
\end{proof}

\begin{observation}
\label{obs:doors_at_both_poles}
Suppose that, for each $i\in[2]$, ${\bf B}$ has a $p_{i}$-up-pencil or a strong $p_{i}$-up-door that stays at $p_{i}$. Then ${\bf B}$ is a 2-bulb, and it has no down-pencil and no strong down-door. The same holds if we exchange up and down.
\end{observation}

\begin{proof}
By the symmetry between up and down, we suppose that, for each $i\in[2]$, ${\bf B}$ has a $p_{i}$-up-pencil or a strong $p_{i}$-up-door that stays at $p_{i}$. For $i\in[2]$, we say that $P_{\rm up}$ is of \emph{type T at $p_{i}$} if ${\bf B}$ has a $p_{i}$-up-pencil or the $p_{i}$-up-lateral link is of case~(i), and of \emph{type D at $p_{i}$} otherwise. We define a vertex $q$ for $p_{1}$ and a vertex $r$ for $p_{2}$ as follows.
If $P_{\rm up}$ is of type T at $p_{1}$, let $q$ be the $p_{1}$-up-base if the $p_{1}$-up-lateral link is of case~(i), and the vertex $q_{\rm first}$ of the $p_{1}$-up-pencil otherwise. In both cases, ${\bf B}$ has a $p_{1}$-up-chord with endpoints $p_{1}$ and $q$, and $P_{\rm up}[p_{1},q]$ has length at least two.
If $P_{\rm up}$ is of type D at $p_{1}$, then the $p_{1}$-up-door is strong and stays at $p_{1}$, its lateral link is of case~(ii) or~(iii), and ${\bf B}$ has no $p_{1}$-up-pencil; let $q$ be the $p_{1}$-up-base. By \autoref{lem:pole_minors}(b), ${\bf B}$ has no $p_{1}$-up-chord, and the implant on $q$ contains a path $qcd$; in particular, $q$ has degree at least three in $B$.
We define $r$ in the same way for $p_{2}$; in type D at $p_{2}$, the implant on $r$ contains a path $rc'd'$.
We obtain a 2-graph $(H_{\rm up},p_{1},p_{2})$ from $P_{\rm up}$, the chords and the paths above.

\emph{Type T at both poles.} The non-pole endpoint of a $p_{1}$-up-chord is at least as close to $p_{1}$ as the non-pole endpoint of a $p_{2}$-up-chord (the paragraph after the facts on chords), so $q$ is a vertex of $P_{\rm up}[p_{1},r]$. We contract $P_{\rm up}[q,r]$ to the single vertex $q$, $P_{\rm up}[p_{1},q]$ and $P_{\rm up}[r,p_{2}]$ to paths of length two, and the two chords to edges: $H_{\rm up}$ is the 2-graph (TT) of \autoref{fig:pole_minors}.

\emph{Type D at both poles.} Both doors exist and they do not collide, so $q\neq r$, and, by \autoref{lem:pole_minors}(a), $r$ is an internal vertex of $P_{\rm up}[q,p_{2}]$. We contract $P_{\rm up}[p_{1},q]$ and $P_{\rm up}[r,p_{2}]$ to edges, and $P_{\rm up}[q,r]$ to the single vertex $q$: $H_{\rm up}$ is the 2-graph (Y).

\emph{Type T at $p_{1}$ and type D at $p_{2}$.} The $p_{2}$-up-door exists and does not collide. If the $p_{1}$-up-lateral link is of case~(i), then the $p_{1}$-up-door exists and its base is $q$, so $q\neq r$; as $q$ has degree at least three in $B$, \autoref{lem:pole_minors}(a) shows that $r$ is an internal vertex of $P_{\rm up}[q,p_{2}]$. Otherwise, $q=q_{\rm first}$, which is at least as close to $p_{1}$ as $q_{\rm last}$, and the $p_{2}$-up-base $r$ is at least as close to $p_{2}$ as $q_{\rm last}$ (paragraph on pencils). In both cases, $q$ is a vertex of $P_{\rm up}[p_{1},r]$.

If $q\neq r$, we contract $P_{\rm up}[p_{1},q]$ to a path of length two, and the chord, $P_{\rm up}[q,r]$ and $P_{\rm up}[r,p_{2}]$ to edges: $H_{\rm up}$ is the 2-graph (TD).

If $q=r$, then $q_{\rm first}=q_{\rm last}=r$, so the $p_{1}$-up-pencil has a single link, whose endpoint is $r$, and the $p_{1}$-up-lateral link is not of case~(i). Let $b$ be the neighbor of $r$ in $P_{\rm up}[p_{1},r]$; as this path has length at least two, $b\neq p_{1}$. Suppose that $P_{\rm up}[p_{1},r]$ is the path $p_{1}br$. Then $b$ has degree at least three in $B$, as otherwise the $p_{1}$-up-lateral link would be of case~(i). Let $w$ be a neighbor of $b$ other than $p_{1}$ and $r$. If $w\in V(\overline{B})$, then $bw$ is an edge of a chord with endpoint $b$, as in the proof of \autoref{lem:pole_minors}(c). This chord is not horizontal and not a down-chord. It is not a $p_{1}$-up-chord, as $P_{\rm up}[p_{1},b]$ has length one; it is not a $p_{2}$-up-chord, as then the endpoint $r$ of a $p_{1}$-up-chord would be farther from $p_{1}$ than the endpoint $b$ of a $p_{2}$-up-chord; and it is not a crossing chord, as crossing links are parallel to the $p_{1}$-up-pencil and $b$ is closer to $p_{1}$ than $q_{\rm last}=r$. So $w\notin V(\overline{B})$, and $bw$ is an edge of the implant on $b$.
We delete the edge of $P_{\rm up}$ that is incident to $p_{1}$. If $P_{\rm up}[p_{1},r]$ has length at least three, we contract the rest of $P_{\rm up}[p_{1},r]$, which is a path of length at least two that ends at $r$, to a path of length two; otherwise, we keep the path $rbw$. We contract the chord with endpoints $p_{1}$ and $r$ and the path $P_{\rm up}[r,p_{2}]$ to edges, and we keep the path $rc'd'$: $H_{\rm up}$ is the 2-graph (Y).

\emph{Type D at $p_{1}$ and type T at $p_{2}$.} This case is symmetric to the previous one, and $H_{\rm up}$ is (Y) or the 2-graph obtained from (TD) by exchanging $p_{1}$ and $p_{2}$.

Suppose that ${\bf B}$ is a 3-bulb, or has a down-pencil or a strong down-door. We obtain a 2-graph $(H_{\rm down},p_{1},p_{2})$ from $P_{\rm down}$ and from a horizontal chord or a down-chord.
\begin{itemize}
\item If ${\bf B}$ is a 3-bulb, it has a horizontal chord (\autoref{obs:three_bulb_horizontal_chord}). This chord and $P_{\rm down}$ are two $(p_{1},p_{2})$-paths with no common internal vertex, and at least one of them has an internal vertex. We contract one of them to a path of length two and the other one to an edge: $H_{\rm down}$ is the 2-graph (C).
\item If, for some $j\in[2]$, ${\bf B}$ has a $p_{j}$-down-pencil, or a strong $p_{j}$-down-door whose lateral link is of case~(i), then ${\bf B}$ has a $p_{j}$-down-chord with endpoints $p_{j}$ and a vertex $s$, and $P_{\rm down}[p_{j},s]$ has length at least two. We contract $P_{\rm down}[s,p_{3-j}]$ to the single vertex $p_{3-j}$, then $P_{\rm down}[p_{j},s]$ to a path of length two and the chord to an edge: $H_{\rm down}$ is again (C).
\item Otherwise, ${\bf B}$ has a strong $p_{j}$-down-door whose lateral link is of case~(ii) or~(iii), for some $j\in[2]$. By \autoref{lem:pole_minors}(b), the implant on its base $s$ contains a path $sgh$. We contract $P_{\rm down}[p_{1},s]$ and $P_{\rm down}[s,p_{2}]$ to edges: $H_{\rm down}$ is the 2-graph (S).
\end{itemize}
Exchanging $p_{1}$ and $p_{2}$ maps (C) and (S) to themselves. So we may assume that $H_{\rm up}$ is (TT), (TD) or (Y), and then $H^{\triangle}$ contains the graph of ${\bf obs}({\cal G})$ shown below, where $H_{\rm up}$ is given by the column and $H_{\rm down}$ by the row.
\[
{\renewcommand{\arraystretch}{2.6}
\begin{array}{c|ccc}
 & \text{(TT)} & \text{(TD)} & \text{(Y)}\\\hline
\text{(C)} & \obspwpw{6-4-1} & \obspwpw{8-3-1} & \obspwpw{12-4-1}\\
\text{(S)} & \obspwpw{8-3-1} & \obspwpw{11-2-1} & \obspwpw{14-3-2}
\end{array}}
\]
\end{proof}

\begin{observation}
\label{obs:three_bulb_implants}
If ${\bf B}$ is a 3-bulb, then every implant of ${\bf B}$ is a rooted caterpillar. In particular, every door of a 3-bulb is normal.
\end{observation}

\begin{proof}
Let $x$ be a vertex whose implant is not a rooted caterpillar. By \autoref{obs:implant_caterpillar}, $x$ is an up-colliding or a down-colliding base, say an up-colliding base, and, as the implant is a tree, it contains the rooted graph \raisebox{-.4ex}{\dispg{.6}{catobs2}} (two paths of length two that start at $x$) as a rooted minor.
By \autoref{obs:three_bulb_horizontal_chord}, ${\bf B}$ has a horizontal chord. We contract $P_{\rm up}[p_{1},x]$ and $P_{\rm up}[x,p_{2}]$ to edges, we replace the implant on $x$ by this rooted minor, and, as in the proof of \autoref{obs:doors_at_both_poles}, we contract $P_{\rm down}$ and the horizontal chord to the 2-graph (C) of \autoref{fig:pole_minors}. The graph $H$ that we obtain is the union of the 2-graphs (Y) and (C), and $H^{\triangle}$ is $\obspwpw{12-4-1}\in{\bf obs}({\cal G})$.
\end{proof}


\autoref{lem:bulb_characterization} characterizes the abstract bulbs. The other statements of this section on bulbs give necessary conditions for a 2-graph to be an abstract bulb, but they are not sufficient. For example, let $B$ consist of a path $p_{1}up_{2}$, where the implant on $u$ is a strong rooted double caterpillar formed by two paths of length two that start at $u$, and of a path $p_{1}d_{1}d_{2}p_{2}$, where the implant on $d_{2}$ is a path of length two that starts at $d_{2}$. Then $(B,p_{1},p_{2})$ satisfies all these conditions, as all its doors collide and so none stays at its pole, but it is not an abstract bulb: $B$ with a triangle glued at each pole has pathwidth three. The classification of \autoref{sec:exact_counting} uses further conditions in each case (this example is excluded in Subcase I.$\alpha$.3, where all doors are normal), and \autoref{sec:bulbs_converse} shows that every structure counted there is an abstract bulb. 

\section{Classification and enumeration of bulbs}\label{sec:exact_counting}

In this section we compute the generating functions of abstract bulbs. \autoref{sec:enumeration_preliminaries} recalls the symbolic method, and \autoref{sec:basic_objects_gf} gives the generating functions of the basic objects (\autoref{tab:labelled_basic_gf} and \autoref{tab:unlabelled_basic_gf}). \autoref{sec:bulb_classification} states the classification of bulbs (\autoref{th:bulb_classification}); its two cases are treated in \autoref{sec:bulbs_case_I} and \autoref{sec:bulbs_case_II}, and \autoref{sec:bulbs_converse} shows that every structure counted there is an abstract bulb of the case in which it is counted.

\subsection{Preliminaries on enumeration}\label{sec:enumeration_preliminaries}

This subsection recalls the symbolic method \cite[Part A]{Fl08}, which gives the generating functions of the objects of \autoref{sec:structure_of_bulbs}.
In this subsection, $\mathcal G$ and $\mathcal H$ denote arbitrary classes of graphs. Given a class of labeled graphs $\mathcal G$, we let $\Gcal_n$ be the set of graphs in $\Gcal$ with $n$ vertices and $g_n=|\Gcal_n|$. The exponential  generating function of the class is
$$G(x) = \sum_{n\ge0} g_n \frac{x^n}{n!}.
$$
For two classes of graphs $\mathcal G$ and $\mathcal H$, their disjoint union is denoted by $\mathcal G + \mathcal H$.
The labeled product $\mathcal G * \mathcal H$ is obtained by forming the ordered pairs $(G,H)\in\mathcal G\times\mathcal H$ and performing all possible order-consistent relabelings \cite[Definition~II.3]{Fl08}.
That is, if $G\in\mathcal G_n$ and $H\in\mathcal H_m$, the $n+m$ vertices of the disjoint union of $G$ and $H$ receive the labels $1,2,\dots,n+m$, each label once, in all ways that keep the relative order of the labels of $G$ and the relative order of the labels of $H$.
So each pair $(G,H)$ gives $\binom{n+m}{n}$ elements of size $n+m$ of $\mathcal G * \mathcal H$, and the exponential generating function of $\mathcal G * \mathcal H$ is $G(x)H(x)$.
The sequence construction is defined as
$$
\genf{seq}(\mathcal G) = \{\varepsilon\} + \mathcal G + (\mathcal G * \mathcal G) + (\mathcal G * \mathcal G* \Gcal) +  \cdots,
$$
where $\varepsilon$ denotes the empty sequence. For $\ell\in \mathbb{N}$, we write $\seq_{\geq\ell}(\mathcal{G})$ for the class of the sequences with at least $\ell$ entries.

The set construction is defined as
$
\genf{set}(\mathcal G) = \genf{seq} (\mathcal G) / \sim,
$
where $\sim$ is the equivalence relation identifying two sequences if they differ only by the ordering of their entries. As the graphs are labeled, a sequence has no repeated entries. For $\ell \in \mathbb{N}$, $\genf{set}_{\geq \ell}(\mathcal{G})$ is defined in the same way as for sequences.

\autoref{tab:labelled_constructions} gives the generating functions of these constructions.

\begin{table}[H]
	\renewcommand{\arraystretch}{1.5}
	\begin{center}
		\begin{tabular}{||c|c||}
				\hline
				\textbf{Construction} & \textbf{Encoding}\\
				\hline
				$\mathcal G + \mathcal H$ & $G(x) + H(x)$ \\
				$\mathcal G * \mathcal H$ & $G(x)  H(x)$ \\
				$\genf{seq}(\mathcal G)$ & $\ds\frac{1}{1-G(x)}$ \\
				$\genf{seq}_{\geq \ell}(\mathcal G)$ & $\ds\frac{G(x)^{\ell}}{1-G(x)}$ \\
				$\genf{set}(\mathcal G)$ & $\exp{(G(x))}$\\
				$\genf{set}_{\geq \ell}(\mathcal G)$ & $\exp{(G(x))}-\sum_{i=0}^{\ell-1}\frac{G(x)^i}{i!}$\\
				\hline
		\end{tabular}
	\end{center}
	\caption{Exponential generating functions of the constructions on classes of labeled graphs.}
	\label{tab:labelled_constructions}
\end{table}

We use more variables in generating functions to mark other parameters. The variable $y$ marks the edges: if $g_{n,m}$ is the number of graphs in $\Gcal$ with $n$ vertices and $m$ edges, then $G(x,y)=\sum_{n,m\geq 0} g_{n,m} \frac{x^n}{n!} y^m$, and $G(x,1)=G(x)$.

\paragraph{Unlabeled classes.} We recall the basic constructions for unlabeled graphs (see \cite[Chapter I]{Fl08}).
Given a class of unlabeled graphs $\mathcal G$, we let $g_n$ be the number of graphs in $\Gcal$ with $n$ vertices. The ordinary generating function of the class is
$$G(x) = \sum_{n\ge0} g_n x^n.
$$
As in the labeled case, we define the sum of two classes $\Gcal + \Hcal$ as the disjoint union, and the product $\Gcal \times \Hcal$ as the ordinary Cartesian product. The sequence construction is also
$$
\genf{seq}(\mathcal G) = \{\varepsilon\} + \mathcal G + (\mathcal G \times \mathcal G) + (\mathcal G \times \mathcal G\times  \Gcal) +  \cdots,
$$
where $\varepsilon$ denotes the empty sequence. The multiset construction is defined as
$$
\genf{mul}(\mathcal G) = \genf{seq} (\mathcal G) / \sim,
$$
where $\sim$ is the equivalence relation identifying two sequences if they differ only by the ordering of their entries. As the graphs are unlabeled,
we obtain a multiset, and not a set as in the labeled case. We also write 
$$\genf{mul_{=2}}(\Gcal)= \mathcal G \times \mathcal{G} / \sim.$$
\autoref{tab:unlabelled_constructions} gives the generating functions of these constructions, and of the multisets of size two, which occur often.
\begin{table}[H]
	\renewcommand{\arraystretch}{1.5}
	\begin{center}
		\begin{tabular}{||c|c||}
				\hline
				\textbf{Construction} & \textbf{Encoding}\\
				\hline
				$\Gcal  +\Hcal$  & $G(x) + H(x)$ \\
				$\Gcal \times \Hcal$ & $G(x)  H(x)$ \\
				$\genf{seq}(\Gcal)$ & $\ds\frac{1}{1-G(x)}$ \\
				$\genf{seq}_{\geq \ell}(\mathcal G)$ & $\ds\frac{G(x)^{\ell}}{1-G(x)}$ \\
				$\genf{mul}(\Gcal)$ & $\exp\left(\sum_{i\geq 1} \frac{1}{i}G(x^i)\right)$\\
				$\genf{mul_{=2}}(\Gcal)$ & $\frac{1}{2}(G(x)^2+G(x^2))$\\
				\hline
		\end{tabular}
	\end{center}
	\caption{Ordinary generating functions of the constructions on classes of unlabeled graphs.}
	\label{tab:unlabelled_constructions}
\end{table}
When the variable $y$ marks the edges, in the multiset construction both $x$ and $y$ are raised to the same power; see \cite[Theorem III.1]{Fl08}. For instance, the generating function of $\genf{mul_{=2}}(\Gcal)$ is
$$
	 \frac{1}{2}\left(G(x,y)^2+G(x^2,y^2)\right).
	$$

\subsection{Basic objects}\label{sec:basic_objects_gf}

This subsection gives the generating functions of the basic objects from which the bulbs and the stems are built, and the pictures that represent these objects in the figures of the rest of this section.

We start with the labeled case. \autoref{tab:labelled_basic_gf} gives the generating function of each type of object (locks, links, pencils, caterpillars, doors, and others) and, for the objects of bulbs, the picture that represents it, where $x$ marks the labeled vertices and $y$ marks the (unlabeled) edges. We explain each entry below.

\paragraph{Locks.} We draw locks as \pwfigh{0.52cm}{hair2}. The graph of a lock is a rooted star: $x$ marks the root, and $\genf{set} (xy)$ marks the leaves of the star and the edges to them. For 1-locks we subtract $x$, which corresponds to the star with one vertex and no edge.

A sequence of locks consists of a (possibly empty) sequence of pairs (edge, lock), followed by an edge. A 1-sequence of locks consists of a lock, followed by a (possibly empty) sequence of pairs (edge, lock), and a 2-sequence of locks consists of a lock, followed by a non-empty sequence of pairs (edge, lock). The generating function $\genf{S}$ counts the edge before the first lock and the edge after the last lock; the generating functions $\genf{S}_1$ and $\genf{S}_2$ do not count them. We draw sequences of locks as \pwfigh{2.4mm}{sequencwicks}, with the variations given in \autoref{tab:labelled_basic_gf}.

\paragraph{Links.} We draw links as \pwfigh{3.6mm}{link1}.
The generating function of a link does not count its endpoints.
The generating function of a link is $\genf{L}=(1+y)\genf{set}(xy^2)-1$: the term $\genf{set}(xy^2)$ corresponds to a (possibly empty) collection of paths of length two joining the endpoints $p$ and $q$ of the link, the factor $1+y$ encodes whether or not we add the edge $pq$, and we subtract 1, as a link has at least one edge.
A \emph{2-link} is a link that is not a single edge, and a \emph{strong link} is a 2-link that is not a single path of length two. For a 2-link we subtract $y$, the link that consists of a single edge. For a strong link we also subtract
the link that consists of a single path of length two, encoded by $xy^2$.

\paragraph{Pencils.} We draw pencils as

\pwfigh{4.5mm}{pencil2}.
The generating function $\genf{P}$ of a pencil $(P,p_{i},q_{\rm first},q_{\rm last})$ counts the vertices and edges of $P$ other than the pole $p_{i}$ and the vertex $q_{\rm last}$; the vertex $q_{\rm last}$ and its implant are counted elsewhere in the generating function of each case. It is
\[
\genf{P}=\genf{L}+\genf{L}\genf{H}y\cdot\seq\bigl(y(\genf{H}+\genf{L}\genf{H})\bigr)\genf{L}.
\]
The term $\genf{L}$ counts the pencils with a single link, where $q_{\rm first}=q_{\rm last}$. In the second term, the first factor $\genf{L}$ is the link to $q_{\rm first}$, and the factor $\genf{H}$ is the vertex $q_{\rm first}$ with its lock; each element of the sequence is an edge of $Q$ followed by the next vertex of $Q$ with its lock, and this vertex is the endpoint of a link ($\genf{L}\genf{H}$) or not ($\genf{H}$); the factor $y$ before the sequence is the edge of $Q$ that ends at $q_{\rm last}$, and the last factor $\genf{L}$ is the link to $q_{\rm last}$.

\paragraph{Unrooted caterpillars and related families.} An \emph{unrooted caterpillar} is a caterpillar, which, unlike a rooted caterpillar, has no root; it is either a single lock, or a sequence of at least two locks whose first and last locks have at least one edge. The corresponding generating function is
$$\genf{J}:=\genf{J}(x,y)=\genf{H} +\frac{1}{2} y(\genf{H}-x)^2\seq(y\genf{H})
-\frac{1}{2}yx^2,$$
where the factor $1/2$ is needed because the spine can be reversed, and the subtracted term is needed so that the single edge is counted correctly. An apex caterpillar is obtained from a caterpillar $C$ by adding a new vertex $v$ adjacent to a non-empty set of vertices of $C$. So its generating function is
 $$\genf{T} =x (\genf{J}((1+y)x,y)-\genf{J}(x,y)).$$
The factor $x$ is the new vertex $v$; replacing $x$ by $(1+y)x$ in $\genf{J}$ chooses, for each vertex of $C$, whether it is adjacent to $v$; and subtracting $\genf{J}(x,y)$ removes the case in which $v$ has no neighbor in $C$.
A stem is a set of apex caterpillars whose roots are identified. The series $\genf{T}/x$ does not count the root, hence the term $\mathsf{set}\left(\frac{\genf{T}}{x}\right)$, and the factor $x$ counts the common root.

\paragraph{Rooted caterpillars and rooted double caterpillars.} We draw all classes of rooted caterpillars as \pwfigh{0.45cm}{rcater}, and rooted double caterpillars as \pwfigh{0.45cm}{dcater}.
A rooted caterpillar is either a lock or a sequence of at least two locks; the last lock has at least one edge, so that the encoding is unique. So
$\genf{R}=\genf{H}+ \genf{H}y \cdot \mathsf{seq}(y\genf{H})\genf{H}_{1}$. 
For rooted 1-caterpillars we exclude the single vertex, and for rooted 2-caterpillars we also exclude the single locks. So their generating functions are 
$\genf{R}_{1}=\genf{R}-x$ and
 $\genf{R}_{2}=\genf{R}-\genf{H}$. A strong rooted double caterpillar consists of a lock at the root and of two edges from the root to the roots of two rooted 1-caterpillars; these two rooted 1-caterpillars are not ordered, hence the factor $\frac{1}{2}$ in $\genf{Z}^{*}$. A rooted double caterpillar is a rooted caterpillar or a strong rooted double caterpillar, so $\genf{Z}=\genf{R}+\genf{Z}^{*}$.

 \paragraph{Doors.} We draw doors as \pwfigw{7mm}{doora}. Their generating functions follow from the definitions (see \autoref{tab:labelled_basic_gf} for all variants). For instance, a strong door is a strong 1-door or a strong 2-door. A strong 1-door consists of an edge and a rooted 2-caterpillar at the endpoint of the edge that is not a pole ($\genf{D}_{1}^{*}=y\genf{R}_{2}$). A strong 2-door consists either of a strong link $L$ (neither a single edge nor a single path of length two) and a rooted caterpillar at the endpoint of $L$ that is not a pole, or of a path of length two and a rooted 2-caterpillar at the endpoint of the path that is not a pole ($\genf{D}_{2}^{*}=\genf{L}^*\genf{R}+xy^2\genf{R}_{2}$). These series count the normal doors, whose implants are rooted caterpillars; the cases count an exceptional door with $\genf{Z}^{*}$.

\paragraph{Zones.} We draw zones as \pwfigw{9mm}{zonef}. The last part of the table corresponds to the dissection of the cycle $P_{\rm up}\cup P_{\rm down}$ (see \autoref{sec:central_block}) by the crossing links, which are pairwise parallel; a \emph{zone} is the part of this dissection between the leftmost and the rightmost crossing links, that is, the crossing links whose endpoints are closest to $p_{1}$ and to $p_{2}$ (see the start of Subcase I.$\beta$). The basic pieces are up and down triangles ($\triangleup$ and $\triangledown$) and squares ($\square$), defined at the start of Subcase I.$\beta$. In a down triangle, the locks on the internal vertices of the subpath of $P_{\rm down}$ between the two vertices of the triangle on $P_{\rm down}$ form a sequence of locks; in an up triangle, the same holds for $P_{\rm up}$, and in a square, for both ${\bf B}$-paths. Each piece counts the crossing link on its right, so $\genf{F}$ does not count the leftmost crossing link, which the cases count with a factor $\genf{L}$. The 1-zones and the $+$-zones, counted by $\genf{F}_{1}$ and $\genf{F}^{+}$, are defined in I.$\beta$.1.3.a.ii and I.$\beta$.1.3.b.

\begin{table}[H]
	\renewcommand{\arraystretch}{1.2}
\begin{center}
\scalebox{1}{\begin{tabular}{||c|l|l||}
\hline
\textbf{Icon} & \textbf{Name} & \textbf{Generating function} \\
\hline
\raisebox{-.4ex}{\pwfigh{0.52cm}{hair2}}& Lock & $\genf{H}=x \cdot \mathsf{set}(yx)$ \\

& $1$-lock & $\genf{H}_{1}=\genf{H}-x$ \\ \hline
\raisebox{-.3ex}{\pwfigh{2.4mm}{sequencwicks}} & Sequence of locks  & $\genf{S}=y \cdot \seq(y\genf{H})$\\


\raisebox{-.3ex}{\pwfigh{2.4mm}{seqw}}     &$1$-sequence of locks & $\genf{S}_{1}=\genf{H} \cdot \seq(y\genf{H})$ \\


\raisebox{-.3ex}{\pwfigh{2.4mm}{sequence1}}   & 2-sequence of locks  &  $\genf{S}_{2}=\genf{H} \cdot \seq_{\geq 1}(y\genf{H})=\genf{S}_{1}-\genf{H}$ \\
\hline

\raisebox{-.4ex}{\pwfigh{3.6mm}{link1}} & Link & $\genf{L}=\mathsf{set}_{\geq 1}(xy^2)+y \cdot \mathsf{set}(xy^2)$\\

& $2$-link & $\genf{L}_{2}=\genf{L}-y$ \\

 & Strong link & $\genf{L}^{*}=\genf{L}_2-xy^2$\\
 \hline

\raisebox{-.7ex}{\pwfigh{4.5mm}{pencil2}}  & Pencil & $\genf{P}=\genf{L}+\genf{L}\genf{H}y \cdot \mathsf{seq}(y(\genf{H}+\genf{L}\genf{H}))\genf{L}$ \\
\hline

& 	Unrooted caterpillar & $\genf{J}=\genf{H} +\frac{1}{2} y(\genf{H}-x)^2\cdot\seq(y\genf{H})
-\frac{1}{2}yx^2$ \\

& Apex caterpillar &  $\genf{T} =x (\genf{J}((1+y)x,y)-\genf{J}(x,y))$ \\

& Stem &  $\genf{W}=x\cdot \mathsf{set}\left(\frac{\genf{T}}{x}\right)$\\
\hline


\raisebox{-.4ex}{\pwfigh{0.45cm}{rcater}} & Rooted caterpillar  & $\genf{R}=\genf{H}+ \genf{H}y \cdot \mathsf{seq}(y\genf{H})\genf{H}_{1}$ \\

& Rooted 1-caterpillar  & $\genf{R}_{1}=\genf{R}-x$ \\
 &Rooted 2-caterpillar  & $\genf{R}_{2}=\genf{R}-\genf{H}$\\
 \hline


\raisebox{-.4ex}{\pwfigh{0.45cm}{dcater}}  &Rooted double caterpillar &  $\genf{Z}=\genf{R}+\genf{Z}^*$ \\

& Strong rooted double caterpillar  & $\genf{Z}^{*}=\genf{H}\frac{1}{2}{(y\genf{R}_{1})^2}$ \\
\hline


\raisebox{-.8ex}{\pwfigw{7mm}{doora}} & 1-door & $\genf{D}_{1}=y\genf{R}_{1}$ \\

&2-door & $\genf{D}_{2}=\genf{L}_{2}\genf{R}$\\

 &Strong 1-door & $\genf{D}_{1}^{*}=y\genf{R}_{2}$ \\

&Strong 2-door & $\genf{D}_{2}^{*}=\genf{L}^*\genf{R}+xy^2\genf{R}_{2}$ \\

&Door & $\genf{D}=\genf{D}_{1}+\genf{D}_{2}$ \\

 &Strong door & $\genf{D}^{*}=\genf{D}_{1}^{*}+\genf{D}^{*}_{2}$\\

&Trivial door & $\genf{D}_{0}=y\genf{H}_{1}+xy^2\genf{H}$ \\
\hline

& Up/Down triangle & $\triangleup,\, \triangledown=\genf{S}\genf{L}\genf{H}$ \\

& Square & $\square=(\genf{S}\genf{H})^2\genf{L}$ \\

\raisebox{-.8ex}{\pwfigw{9mm}{zonef}} & Zone &  $\genf{F}=\seq(\square+\triangledown+\triangleup)$ \\

 &$1$-zone & $\genf{F}_{1}=\seq(\triangledown)\cdot(\square+\triangleup)\cdot\genf{F}$ \\

 &$+$-zone & $\genf{F}^+=\seq_{\geq 1}(\square+\triangledown+\triangleup)$  \\

\hline
\end{tabular}}
\end{center}

\caption{Exponential generating functions of the basic objects of bulbs and stems in the labeled setting.
 Labeled vertices are black and unlabeled vertices are white. The operators $\genf{set}$ and $\genf{seq}$ are defined in \autoref{sec:enumeration_preliminaries}. The link icon is drawn in red, the color of lateral links; in the figures of the cases, it is teal for a crossing link and purple for the horizontal link.}
 \label{tab:labelled_basic_gf}
\end{table}

\begin{figure}[htb]
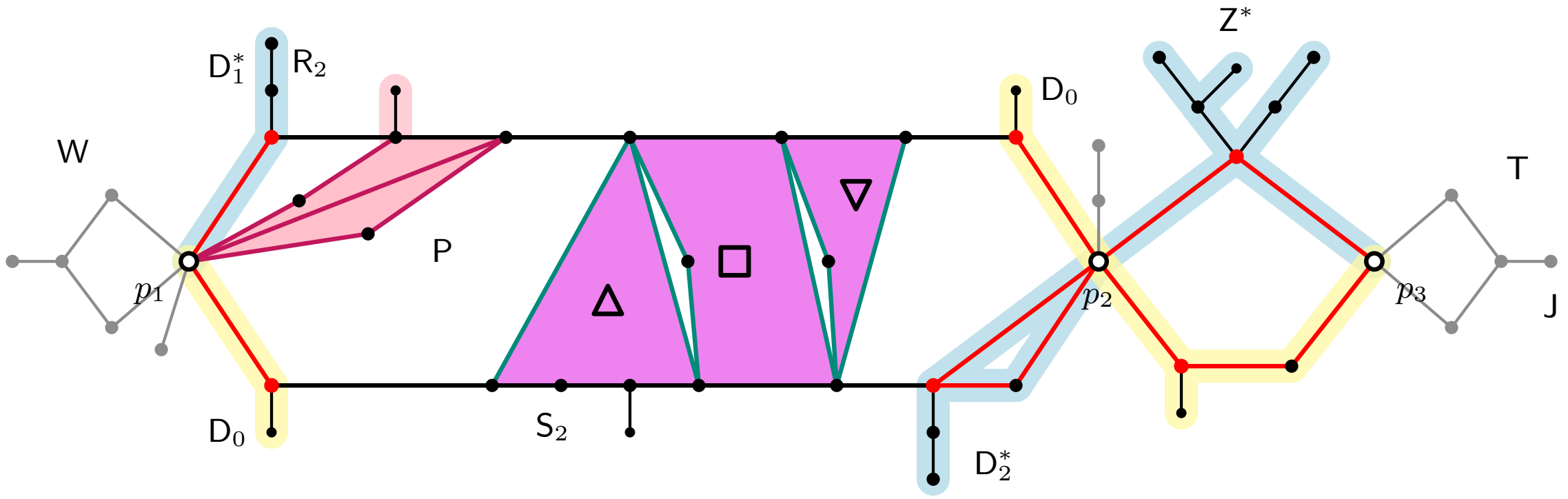

\begin{center}
\pwfigs{\bulbfigscale}{bulbobjects}
\end{center}
\caption{Two bulbs joined at the pole $p_{2}$, in which all objects of \autoref{tab:labelled_basic_gf} appear; the stems at the poles are drawn in gray. As in \autoref{sec:structure_of_bulbs}, lateral links are \red{red}, bases are \red{red} vertices, pencil links are \textcolor{pwPencil}{rose}, and crossing links are \textcolor{pwCross}{teal}; strong doors are shaded in light blue and trivial doors in pale yellow; as in \autoref{tab:labelled_basic_gf}, the pencil is pink and the triangles and the square of the zone are violet.
\emph{Left bulb} (case I.$\beta$.3.2.a): $P_{\rm up}$ is the top path and $P_{\rm down}$ the bottom path.
The $p_{1}$-up-door is a strong 1-door ($\genf{D}_{1}^{*}$): an edge and a rooted 2-caterpillar ($\genf{R}_{2}$, hence also a rooted 1-caterpillar and a rooted caterpillar).
The $p_{2}$-down-door is a strong 2-door ($\genf{D}_{2}^{*}$): a strong link (an edge and a path of length two) and a rooted 2-caterpillar.
The $p_{1}$-down-door and the $p_{2}$-up-door are trivial 1-doors ($\genf{D}_{0}$): an edge and a 1-lock.
The $p_{1}$-up-pencil ($\genf{P}$) consists of a 2-link (a single path of length two), the lock with one edge on its vertex $q_{\rm first}$, the edge of $Q$ from $q_{\rm first}$ to $q_{\rm last}$, and a strong link (an edge and a path of length two).
The crossing links form a zone: a down triangle ($\protect\triangledown$), a square ($\protect\square$) and an up triangle ($\protect\triangleup$); two crossing links are single edges, and two are strong links (an edge and a path of length two).
The internal vertices of the ${\bf B}$-paths carry locks, with or without edges ($\genf{H}$, $\genf{H}_{1}$); the two vertices of $P_{\rm down}$ strictly between the two vertices of the down triangle on $P_{\rm down}$ form a 2-sequence of locks ($\genf{S}_{2}$), and the edge of $P_{\rm up}$ between the vertex $q_{\rm last}$ of the pencil and the endpoint of the leftmost crossing link on $P_{\rm up}$ is an empty sequence of locks.
\emph{Right bulb} (case I.$\alpha$.2.2.a): the base of its two colliding up-doors carries a strong rooted double caterpillar ($\genf{Z}^{*}$); its two down-doors are a trivial 1-door and a trivial 2-door (a path of length two and a lock), and they collide.
\emph{Stems:} the $p_{1}$-stem ($\genf{W}$) is the union of two apex caterpillars; the $p_{3}$-stem is one apex caterpillar ($\genf{T}$), made of $p_{3}$ and an unrooted caterpillar ($\genf{J}$); the $p_{2}$-stem is a path of length two.}
\label{fig:bulb_objects}
\end{figure}

All objects of \autoref{tab:labelled_basic_gf} appear in \autoref{fig:bulb_objects}: the objects of bulbs in its two bulbs, which are joined at a common pole, and the objects of stems in the stems at the poles.

In the unlabeled case, the symmetries of the objects change some of the generating functions. We describe the differences from the labeled case. In the expressions for $\genf{H}$ and $\genf{L}$, sequences replace sets. For example, there is only one unlabeled lock with $n$ vertices, and there are $n$ labeled locks with $n$ vertices (one for each choice of the root). In the same way, the expression for $\genf{Z}^{*}$ uses a multiset of size two instead of a set, so both variables $x$ and $y$ are squared in the corresponding substitution.

The expressions for unrooted caterpillars, apex caterpillars and stems also change. An unrooted caterpillar that is not a lock is a sequence of at least two locks, joined by edges, whose first and last locks are 1-locks, and this sequence can be read in two directions. The term $\frac{1}{2}y(\genf{H}-x)^2\cdot\seq(y\genf{H})$ counts such a caterpillar once if its two readings are different, and with weight $\frac{1}{2}$ if its two readings are equal. In the second case, the sequence consists of a sequence $\genf{A}$ of locks that starts with a 1-lock, then either an edge (even number of locks) or an edge, a lock and an edge (odd number of locks), and then $\genf{A}$ in reverse order. The term $\frac{1}{2}(y+y^2\genf{H})\genf{A}(x^2,y^2)$ counts the missing half of these caterpillars. The term $-\frac{1}{2}yx^2$ of \autoref{tab:labelled_basic_gf} disappears, because $\genf{H}$ counts the graph with one edge once. At $y=1$,
\[
\genf{J}=\frac{x}{1-x}+\frac{x^{4}}{2(1-x)(1-2x)}+\frac{x^{4}}{2(1-x)(1-2x^{2})},
\]
so, for $n\geq3$, the coefficient of $x^{n}$ in $\genf{J}$ is $1+\bigl(2^{n-4}-\frac{1}{2}\bigr)+\bigl(2^{\lfloor n/2\rfloor-2}-\frac{1}{2}\bigr)=2^{n-4}+2^{\lfloor n/2\rfloor-2}$. This agrees with the number of caterpillars with $n$ vertices computed by Harary and Schwenk~\cite{HararyS73numb}. In an apex caterpillar, each vertex of the caterpillar is adjacent to the apex or not, and $y$ also marks the edges between the apex and the caterpillar. In a lock, the leaves adjacent to the apex and the other leaves form two multisets, which gives $\genf{H}^{\circ}$. The expression for $\genf{J}^{\circ}$ is the expression for $\genf{J}$ with $\genf{H}^{\circ}$ in place of $\genf{H}$ and $(1+y)x$ in place of $x$, together with the term $-x^2y^2$: the series $\genf{H}^{\circ}$ counts twice the graph with one edge in which exactly one vertex is adjacent to the apex. In the expression for $\genf{W}$, the set becomes a multiset.

\begin{table}[htp]
	\begin{center}
		\renewcommand{\arraystretch}{1.5}	\scalebox{1}{\begin{tabular}{||c|l|l||}
				\hline
				\textbf{Icon} & \textbf{Name} & \textbf{Generating function} \\
				\hline
				\raisebox{-.4ex}{\pwfigh{0.52cm}{hair2}}& Lock & $\genf{H}=x\cdot \seq(xy)=\ds\frac{x}{1-yx}$ \\
\hline	
				\raisebox{-.4ex}{\pwfigh{3.6mm}{link1}} & Link & $\genf{L}= (1+y)\cdot\seq(y^2x)-1	$\\

\hline
				& Unrooted caterpillar & $\genf{J}=\genf{H}+\frac{1}{2}y(\genf{H}-x)^2\cdot\seq(y\genf{H})+\frac{1}{2}(y+y^2\genf{H})\,\genf{A}(x^2,y^2)$, \\
				& & where $\genf{A}=(\genf{H}-x)\cdot\seq(y\genf{H})$ \\
				& Lock with apex edges & $\genf{H}^{\circ}=(1+y)x\cdot\seq(xy)\cdot\seq(xy^2)$ \\
				& Caterpillar with apex edges & $\genf{J}^{\circ}=\genf{H}^{\circ}-x^2y^2+\frac{1}{2}y(\genf{H}^{\circ}-(1+y)x)^2\cdot\seq(y\genf{H}^{\circ})$ \\
				& & $\phantom{\genf{J}^{\circ}}+\frac{1}{2}(y+y^2\genf{H}^{\circ})\,\genf{A}^{\circ}(x^2,y^2)$, \\
				& & where $\genf{A}^{\circ}=(\genf{H}^{\circ}-(1+y)x)\cdot\seq(y\genf{H}^{\circ})$ \\
				& Apex caterpillar & $\genf{T}=x(\genf{J}^{\circ}-\genf{J})$ \\
				& Stem & $\genf{W}=x\cdot\exp\Big(\ds\sum_{i\geq 1}\frac{\genf{T}(x^i,y^i)}{i\,x^i}\Big)$ \\
\hline


				\raisebox{-.4ex}{\pwfigh{0.45cm}{dcater}}
				& Strong rooted double caterpillar  & $\genf{Z}^{*}=\genf{H}y^2\frac{1}{2}{(\genf{R}_{1}(x,y)^2+ \genf{R}_{1}(x^2,y^2))}$ \\\hline
				
				\hline
		\end{tabular}}
	\end{center}
		\caption{Unlabeled generating functions. For unlabeled enumeration, the entries of this table replace the entries of \autoref{tab:labelled_basic_gf} with the same name; $\genf{A}$, $\genf{H}^{\circ}$, $\genf{J}^{\circ}$ and $\genf{A}^{\circ}$ are auxiliary series. The other entries of \autoref{tab:labelled_basic_gf} remain the same.}
        \label{tab:unlabelled_basic_gf}
\end{table}%

The basic objects that are not in \autoref{tab:unlabelled_basic_gf} have the expressions of \autoref{tab:labelled_basic_gf}, with the series of \autoref{tab:unlabelled_basic_gf} in place of the labeled ones.

\subsection{Classification of bulbs}\label{sec:bulb_classification}

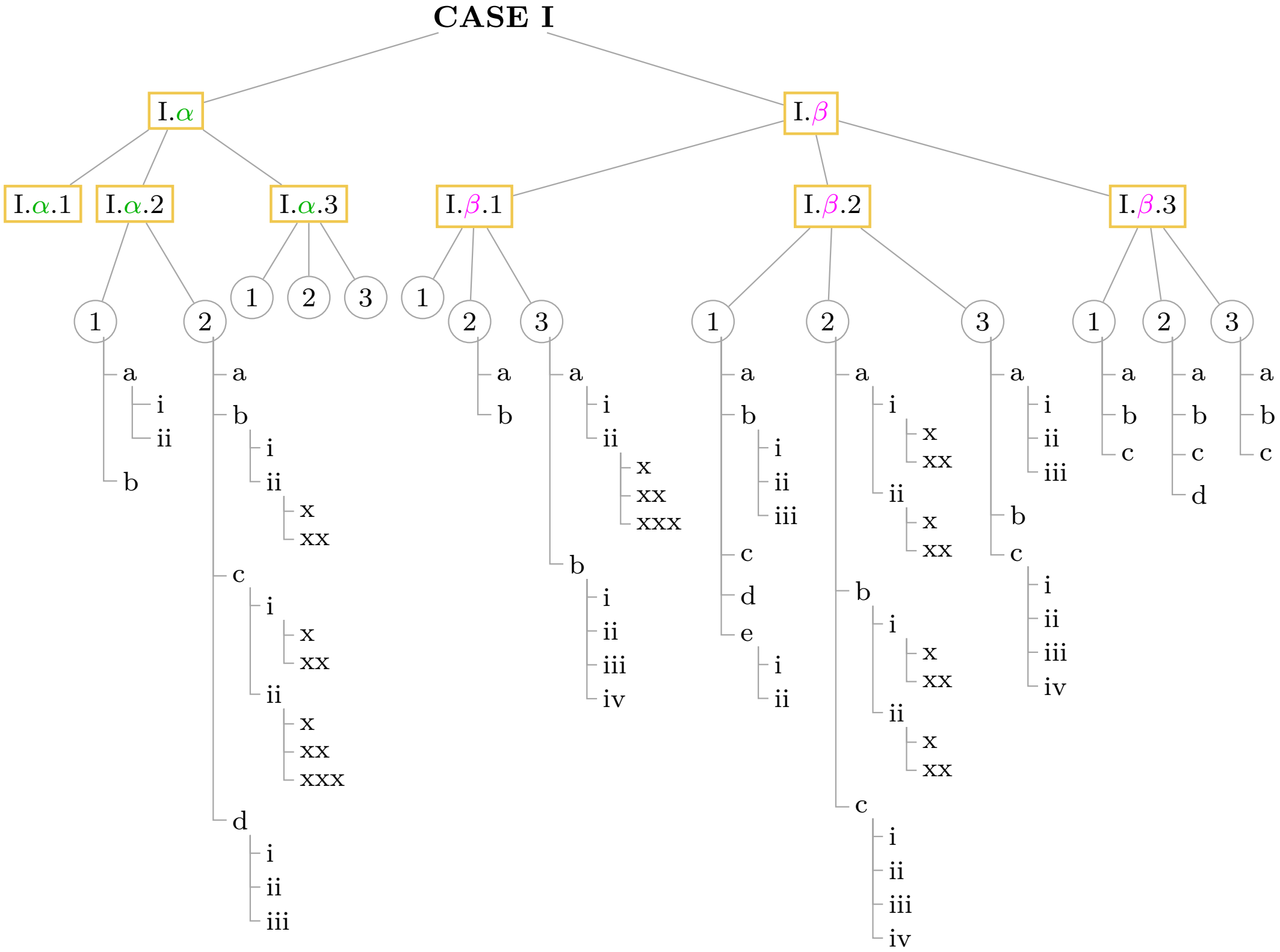
\begin{figure}[!htbp]
\centering
\gdef\pwcasetreeIsize{.85}
\sbox{\pwcasetreeI}{%
\begin{forest}
	for tree={font=\footnotesize, inner sep=1.5pt, s sep=4pt, l sep=11pt, edge={draw=gray!70}},
	/tikz/casehead/.style={font=\small\bfseries},
	/tikz/casebox/.style={draw=chalkyellow, thick, inner sep=2.5pt},
	/tikz/num/.style={draw=gray!70, circle, inner sep=0.8pt, minimum size=1.25em},
	foldertree/.style={num, for descendants={folder, grow'=0, folder indent=0.7em, l sep=10pt, s sep=1.5pt, inner xsep=1.5pt, fit=band}, folder, grow'=0, folder indent=0.7em},
	[CASE I, casehead
		[I.\green{$\alpha$}, casebox
			[I.\green{$\alpha$}.1, casebox]
			[I.\green{$\alpha$}.2, casebox
				[1, foldertree [a [i] [ii]] [b]]
				[2, foldertree [a] [b [i] [ii [x] [xx]]] [c [i [x] [xx]] [ii [x] [xx] [xxx]]] [d [i] [ii] [iii]]]
			]
			[I.\green{$\alpha$}.3, casebox [1, num] [2, num] [3, num]]
		]
		[I.\magenta{$\beta$}, casebox
			[I.\magenta{$\beta$}.1, casebox
				[1, num] [2, foldertree [a] [b]]
				[3, foldertree [a [i] [ii [x] [xx] [xxx]]] [b [i] [ii] [iii] [iv]]]
			]
			[I.\magenta{$\beta$}.2, casebox
				[1, foldertree [a] [b [i] [ii] [iii]] [c] [d] [e [i] [ii]]]
				[2, foldertree [a [i [x] [xx]] [ii [x] [xx]]] [b [i [x] [xx]] [ii [x] [xx]]] [c [i] [ii] [iii] [iv]]]
				[3, foldertree [a [i] [ii] [iii]] [b] [c [i] [ii] [iii] [iv]]]
			]
			[I.\magenta{$\beta$}.3, casebox
				[1, foldertree [a] [b] [c]] [2, foldertree [a] [b] [c] [d]] [3, foldertree [a] [b] [c]]
			]
		]
	]
\end{forest}}%
\global\pwcasetreeIwidth=\wd\pwcasetreeI
\resizebox{\pwcasetreeIsize\textwidth}{!}{\usebox{\pwcasetreeI}}
\caption{The tree of the cases of Case I (2-bulbs) of the classification of bulbs. Each case is joined to the case that contains it, and the label of a case is obtained by appending the label of its node to the label of that case, as in the labels of the generating functions; for example, the lowest leaf below I.\green{$\alpha$}.2 is the case I.\green{$\alpha$}.2.2.d.iii.}
\label{fig:bulb_case_tree_I}
\end{figure}

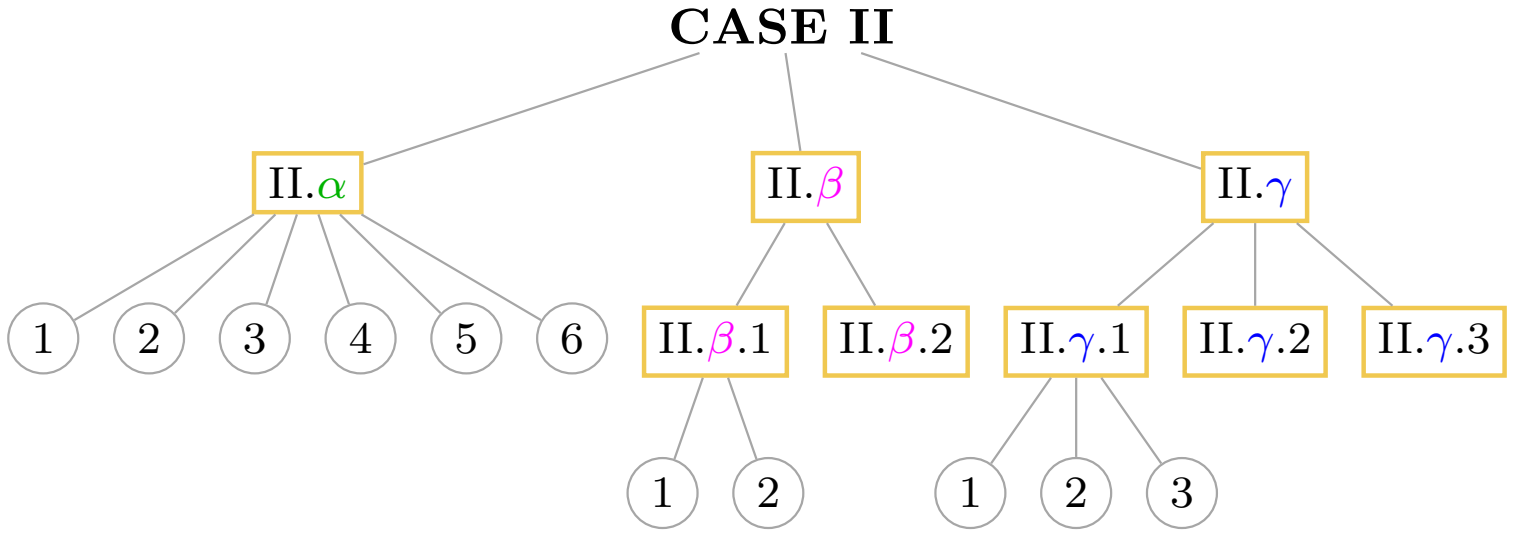
\begin{figure}[!htbp]
\centering
\def\pwcasetreeIIsize{1}
\sbox{\pwcasetreeII}{%
\begin{forest}
	for tree={font=\footnotesize, inner sep=1.5pt, s sep=6pt, l sep=11pt, edge={draw=gray!70}},
	/tikz/casehead/.style={font=\small\bfseries},
	/tikz/casebox/.style={draw=chalkyellow, thick, inner sep=2.5pt},
	/tikz/num/.style={draw=gray!70, circle, inner sep=0.8pt, minimum size=1.25em},
	[CASE II, casehead
		[II.\green{$\alpha$}, casebox [1, num] [2, num] [3, num] [4, num] [5, num] [6, num]]
		[II.\magenta{$\beta$}, casebox
			[II.\magenta{$\beta$}.1, casebox [1, num] [2, num]]
			[II.\magenta{$\beta$}.2, casebox]
		]
		[II.\blue{$\gamma$}, casebox
			[II.\blue{$\gamma$}.1, casebox [1, num] [2, num] [3, num]]
			[II.\blue{$\gamma$}.2, casebox]
			[II.\blue{$\gamma$}.3, casebox]
		]
	]
\end{forest}}%
\resizebox{\pwcasetreeIIsize\dimexpr\pwcasetreeIsize\dimexpr\textwidth*\wd\pwcasetreeII/\pwcasetreeIwidth\relax\relax}{!}{\usebox{\pwcasetreeII}}
\caption{The tree of the cases of Case II (3-bulbs) of the classification of bulbs, drawn as in \autoref{fig:bulb_case_tree_I}. The six cases of II.\green{$\alpha$} are numbered 1 to 6, as in the text.}
\label{fig:bulb_case_tree_II}
\end{figure}

The next theorem states the classification of the non-trivial bulbs into the cases of the trees of \autoref{fig:bulb_case_tree_I} and \autoref{fig:bulb_case_tree_II}.
It gives the generating function of bulbs as the sum of $y$ and of the generating functions of the cases. The rest of this subsection describes the cases, and the proof of the theorem uses \autoref{sec:bulbs_case_I}, \autoref{sec:bulbs_case_II} and \autoref{sec:bulbs_converse}.

\begin{theorem}\label{th:bulb_classification}
Every non-trivial abstract bulb belongs to exactly one leaf of the trees of cases of \autoref{fig:bulb_case_tree_I} and \autoref{fig:bulb_case_tree_II}, and, for each leaf, the generating function given in this section counts the abstract bulbs of this leaf, with $x$ marking the non-pole vertices and $y$ marking the edges.
So the exponential generating function $\mathsf{B}(x,y)$ of abstract bulbs is the sum of $y$ (the trivial bulb) and of the generating functions of the leaves, and $\mathsf{B}(x,1)$ is a rational function of $x$ and $e^{x}$.
With the changes of \autoref{lem:unlabelled_bulbs}, the same holds for the ordinary generating function $\mathsf{B}_{u}(x,y)$ of the isomorphism classes of abstract bulbs, and $\mathsf{B}_{u}(x,1)$ is a rational function of $x$.
\end{theorem}

\begin{proof}
The case analysis of this section shows that every non-trivial abstract bulb satisfies the conditions of exactly one leaf, and that the generating function of a leaf counts the structures that satisfy its conditions; by \autoref{lem:bpaths_choice} and the discussion of the choice of the ${\bf B}$-paths below, the leaf of a bulb and its decomposition shown in the figure of the leaf do not depend on the choice of the ${\bf B}$-paths. Conversely, every structure counted at a leaf is an abstract bulb of this leaf, by \autoref{sec:bulbs_converse}. The statement for $\mathsf{B}_{u}(x,y)$ follows, as the generating functions of the leaves, changed as in \autoref{lem:unlabelled_bulbs}, count the isomorphism classes of the same structures. At $y=1$, the generating functions of \autoref{tab:labelled_basic_gf} that occur in the cases and the series $\seq_{\geq1}(\genf{S}\genf{L}\genf{H})$ and $\genf{set}_{\geq k}(xy^{2})$ are rational functions of $x$ and $e^{x}$, so $\mathsf{B}(x,1)$ is a rational function of $x$ and $e^{x}$ (see also the proof of \autoref{lem:labelled_singularities}). In the same way, with the series of \autoref{tab:unlabelled_basic_gf} and the changes of \autoref{lem:unlabelled_bulbs}, $\mathsf{B}_{u}(x,1)$ is a rational function of $x$.
\end{proof}

The classification has two main cases, 2-bulbs and 3-bulbs (the generating function of the trivial bulb is $y$), and the following subcases (see also \autoref{fig:bulb_case_tree_I} and \autoref{fig:bulb_case_tree_II}), where ${\bf B}$ is a non-trivial bulb:
\begin{itemize}
	\item I: 2-bulbs
	\begin{itemize}
		\item I.\alpha: there is no crossing link
		\begin{itemize}
			\item I.\alpha.1: both ${\bf B}$-paths are empty
			\item I.\alpha.2: exactly one  ${\bf B}$-path is empty
			\item I.\alpha.3: both ${\bf B}$-paths are non-empty
		\end{itemize}
		\item I.\beta: there is a crossing link
		\begin{itemize}
			\item I.\beta.1: no ${\bf B}$-path has a strong door
			\item I.\beta.2: exactly one ${\bf B}$-path has a strong door
			\item I.\beta.3: both ${\bf B}$-paths have a strong door
		\end{itemize}
	\end{itemize}
	\item II: 3-bulbs
	\begin{itemize}
		\item II.\alpha: both ${\bf B}$-paths have length at most two
		\item II.\beta: exactly one ${\bf B}$-path has length at least  three
		\begin{itemize}
			\item II.\beta.1: there is no pencil on this ${\bf B}$-path
			\item II.\beta.2: there is a pencil on this ${\bf B}$-path
		\end{itemize}
		\item II.\gamma: both ${\bf B}$-paths have length at least  three
		\begin{itemize}
			\item II.\gamma.1: ${\bf B}$ has no pencil
			\item II.\gamma.2: ${\bf B}$ has exactly one pencil
			\item II.\gamma.3: ${\bf B}$ has two pencils
		\end{itemize}
	\end{itemize}
\end{itemize}

Let ${\bf B}=(B,p_{1},p_{2})$ be a bulb. If ${\bf B}$ is trivial, its graph is the edge $p_{1}p_{2}$. Otherwise, ${\bf B}$ is either a 2-bulb (Case~I, treated in \autoref{sec:bulbs_case_I}) or a 3-bulb (Case~II, treated in \autoref{sec:bulbs_case_II}); see \autoref{sec:structure_of_bulbs}. By Fact~1 on chords (\autoref{sec:central_block}) and by \autoref{obs:three_bulb_horizontal_chord}, a 2-bulb has no horizontal link, and a 3-bulb has a horizontal link and no crossing link. By the completeness of the description of the central block (\autoref{sec:central_block}), every vertex of the central block of ${\bf B}$ is on a ${\bf B}$-path, or in an up or down link, a lateral link, a crossing link or the horizontal link. Every vertex of $B$ that is not in the central block is in the implant on a non-pole vertex of the cycle $P_{\rm up}\cup P_{\rm down}$ (see \autoref{sec:bulb_outside_central_block}). By \autoref{obs:implant_lock}, the implant on a vertex that is not a base of ${\bf B}$ is a lock. By \autoref{obs:implant_caterpillar} and \autoref{obs:implant_double_caterpillar}, the implant on a base is a rooted caterpillar, except at an up- or down-colliding base, where it is a rooted double caterpillar. In a 3-bulb, every implant is a rooted caterpillar (\autoref{obs:three_bulb_implants}).

In Case~I, Subcase I.$\alpha$ contains the bulbs without crossing links and Subcase I.$\beta$ the bulbs with at least one crossing link. In Subcase I.$\alpha$, the number of empty ${\bf B}$-paths (two, one or none) gives the subcases I.$\alpha$.1, I.$\alpha$.2 and I.$\alpha$.3. In Subcase I.$\beta$, no ${\bf B}$-path is empty: each ${\bf B}$-path has an internal vertex that is an endpoint of a crossing chord, and this vertex is incident to an edge of the central block that is not on the ${\bf B}$-path. Subcase I.$\beta$ is divided according to the number of ${\bf B}$-paths that have a strong door (none, one or two), where the doors of the up-path are the $p_{1}$-up-door and the $p_{2}$-up-door, and similarly for the down-path. This gives the subcases I.$\beta$.1, I.$\beta$.2 and I.$\beta$.3. A ${\bf B}$-path without a strong door is locky. A locky ${\bf B}$-path can have a strong door: its lateral link is then given by case~(i) of its definition.

In Case~II, at most two internally vertex-disjoint $(p_{1},p_{2})$-paths of $B$ have length at least three (\autoref{obs:two_long_paths}), and the number of ${\bf B}$-paths of length at least three (none, one or two) gives the subcases II.$\alpha$, II.$\beta$ and II.$\gamma$. No up or down link ends on a ${\bf B}$-path of length at most two, because the subpath of the ${\bf B}$-path from the pole of such a link to its other endpoint has length at least two, and this other endpoint is not a pole (see \autoref{sec:central_block}). Hence a ${\bf B}$-path of length at most two has no pencil.

The subcases are divided further, as shown in \autoref{fig:bulb_case_tree_I} and \autoref{fig:bulb_case_tree_II}. In most subcases, the next distinction is the number of pencils. A bulb has at most two pencils, and two pencils are at different poles (\autoref{obs:two_pencils}). If, for some $i\in[2]$, ${\bf B}$ has a $p_{i}$-up-pencil, then the $p_{i}$-up-door exists, and the same holds if we exchange up and down (\autoref{obs:two_paths_doors}(a)); the generating functions count this door with $\genf{D}$, $\genf{D}_{0}$ or $\genf{D}^{*}$. The subcases I.$\beta$.1, I.$\beta$.2, I.$\beta$.3 and II.$\gamma$ are divided into the cases with no pencil, with one pencil and with two pencils, and I.$\alpha$.3 into the cases with two pencils, with one pencil and with no pencil. In I.$\alpha$.2, the empty ${\bf B}$-path has no pencil, and the cases are those with at least one pencil and with no pencil. In the case with no pencil, the cases are given by the length of the non-empty ${\bf B}$-path (two, three, four, or at least five), then by whether ${\bf B}$ is up-collisional (in I.$\alpha$.2, the non-empty ${\bf B}$-path is $P_{\rm up}$), and then by the types of the doors or, if ${\bf B}$ is up-collisional, by the number of up-lateral links that are single paths of length two. In II.$\beta$, only the ${\bf B}$-path of length at least three can have a pencil, and the cases are those without and with a pencil on this path. In II.$\alpha$, each ${\bf B}$-path has a single internal vertex: if a ${\bf B}$-path were the edge $p_{1}p_{2}$, a horizontal chord (\autoref{obs:three_bulb_horizontal_chord}), which is then a path of length two, could replace it and increase $|P_{\rm up}|+|P_{\rm down}|$. The six cases are given by the number of these two vertices that have degree more than two in $B$ (zero, one or two) and by whether $p_{1}p_{2}$ is an edge of $B$. The remaining distinctions concern collisions (between the two pencils, between a pencil and the leftmost or rightmost crossing link, between the two doors of the same ${\bf B}$-path, and between a door and a crossing link), the types of the doors (trivial or strong, 1-door or 2-door), the number of strong doors, the implants on the bases of the doors (lock or not), and whether a base is an endpoint of a crossing link; the leftmost and the rightmost crossing links are defined at the start of Subcase I.$\beta$. \autoref{obs:doors_at_a_pole} and \autoref{obs:doors_at_both_poles} exclude some combinations of pencils and strong doors at the poles.

Two symmetries are used in the cases. Exchanging the names of the two ${\bf B}$-paths gives the same bulb. So, when the conditions of a case are not symmetric in the two ${\bf B}$-paths (for example, when exactly one of them is empty), we choose the names as in the description of the case. When the conditions are symmetric in the two ${\bf B}$-paths, the product of their generating functions counts each bulb twice, once for each choice of the up-path, and the generating function of the case has a factor $\frac{1}{2}$ (up/down symmetry). In II.$\alpha$.1, II.$\alpha$.2, II.$\alpha$.4 and II.$\alpha$.5, there is no such factor, because the ${\bf B}$-paths whose middle vertex has degree two in $B$ are counted in the set of all $(p_{1},p_{2})$-paths of length two with this property. In I.$\alpha$.1, only the bulbs whose poles are not adjacent are counted with this factor: if the poles are adjacent, one ${\bf B}$-path is the edge $p_{1}p_{2}$, and each bulb is counted once. In I.$\alpha$.3.3, I.$\beta$.3.1.c and II.$\gamma$.1.3, the conditions are not symmetric, but a bulb can fit the description of the case with both choices of the names; the product then counts it twice, and the generating function of the case subtracts the generating function of these bulbs once. The poles cannot be exchanged: the classification counts abstract bulbs, which are 2-graphs, and the 2-graphs $(B,p_{1},p_{2})$ and $(B,p_{2},p_{1})$ are different (\autoref{sec:basic_concepts}). When a case contains two configurations that differ only by the exchange of $p_{1}$ and $p_{2}$, for example a $p_{1}$-up-pencil and a $p_{2}$-up-pencil, the figure shows the first configuration and the generating function of the case has a factor 2. If the conditions of such a case, or of its subcases, are stated only for the first configuration, then the conditions for the second configuration are obtained from them by exchanging $p_{1}$ and $p_{2}$, and leftmost and rightmost (in I.$\beta$.3, also up and down). In II.$\beta$.1.2 and II.$\gamma$.1.2, a ${\bf B}$-path can fit both configurations; the factor 2 then counts it twice, and the generating function of the case subtracts the generating function of these ${\bf B}$-paths once.

In each case, a figure shows the decomposition of ${\bf B}$ into the objects of \autoref{tab:labelled_basic_gf} (and a few objects defined in the cases), drawn with their icons. In these figures, strong doors are light blue, doors that can be strong or trivial are pale blue, and trivial doors are pale yellow; a link drawn as a region is red if it is a lateral link, teal if it is a crossing link, and purple if it is the horizontal link; a lateral link that is a single edge or a single path of length two is drawn as edges; in II.$\alpha$ and in ${\bf Q}_{2}$, the $(p_{1},p_{2})$-paths of length two are drawn as a light-gray region. A door that the figure draws through its parts (its link and the implant on its base) has no label of its own; where such a door is shaded, the shading has the color of its type. A sequence of crossing links, with the paths between them, is drawn as one region in the color of zones. The generating function of the case is obtained from the generating functions of these objects by sums, differences and products. Each case has a label, such as I.$\alpha$.2.2.c.ii.x, which gives its position in \autoref{fig:bulb_case_tree_I} or \autoref{fig:bulb_case_tree_II}.

The case of a bulb and its decomposition do not depend on the choice of the ${\bf B}$-paths. By \autoref{lem:bpaths_choice} and the paragraph after it, two choices of the ${\bf B}$-paths differ by the names of the two paths, which are treated by the exchange of the names described above, and by an automorphism of $B$ that maps the ${\bf B}$-paths of one choice to those of the other choice and fixes every vertex except the vertices of some pairs of kinds (E1) and (E2). This automorphism maps the objects of ${\bf B}$ defined from one choice (chords, links, lateral links and their bases, doors, pencils, crossing links, the horizontal link, zones, sequences of locks and implants) to the objects defined from the other choice, so ${\bf B}$ satisfies the conditions of the same case for both choices. The automorphism also maps every object of the decomposition of ${\bf B}$ shown in the figure of the case onto itself. The two vertices of a pair of kind (E1) are in a lateral link of case~(i), and so in the door that contains this lateral link. The two vertices of a pair of kind (E2) are the middle vertices of two $(p_{1},p_{2})$-paths of length two, one of which is a ${\bf B}$-path; this happens only in II.$\alpha$, where these paths are counted together, as a set, and in II.$\beta$, where they are in the 2-graph ${\bf Q}_{2}$ defined there. The generating functions count a link as a set of paths, so they do not record which path of a lateral link of case~(i), or which $(p_{1},p_{2})$-path of length two, is on a ${\bf B}$-path.

The next observation collects three consequences of the observations of \autoref{sec:bulb_outside_central_block} that are used in several cases.

\begin{observation}\label{obs:two_paths_doors}
Let ${\bf B}$ be a non-trivial bulb.
\begin{enumerate}[label=(\alph*)]
\item If, for some $i\in[2]$, ${\bf B}$ has a $p_{i}$-up-pencil, then the $p_{i}$-up-door exists. The same holds if we exchange up and down.
\item If one ${\bf B}$-path has an exceptional door, then the other ${\bf B}$-path has no pencil and no strong door.
\item If both ${\bf B}$-paths have a strong door, then there is some $i\in[2]$ such that the $p_{i}$-up-door and the $p_{3-i}$-down-door are strong, ${\bf B}$ has no $p_{3-i}$-up-pencil and no $p_{i}$-down-pencil, neither the $p_{3-i}$-up-lateral link nor the $p_{i}$-down-lateral link is of case~(i), and the implants on the internal vertices of $P_{\rm up}$ other than the $p_{i}$-up-base, and on the internal vertices of $P_{\rm down}$ other than the $p_{3-i}$-down-base, are locks.
\end{enumerate}
\end{observation}

\begin{proof}
(a) By symmetry, we may assume that $i=1$. Let $w$ be the neighbor of $p_{1}$ in $P_{\rm up}$. The vertex $q_{\rm first}$ of the $p_{1}$-up-pencil is an internal vertex of $P_{\rm up}$ at distance at least two from $p_{1}$ (paragraph on up and down links), and it has degree at least three in $B$. So $w$ is not the only internal vertex of $P_{\rm up}$, and if $P_{\rm up}$ has exactly two internal vertices, one of them has degree at least three. Therefore, if $w$ has degree two in $B$, the $p_{1}$-up-lateral link is given by case~(i) or case~(iii) of its definition, and it is not a single edge. If $w$ has degree at least three in $B$, then $w$ is not an endpoint of a chord. Indeed, the endpoint on $P_{\rm up}$ of a crossing link is at least as far from $p_{1}$ as $q_{\rm last}$, because the crossing link is parallel to the $p_{1}$-up-pencil; the endpoints of a horizontal chord are the poles; an up-chord with endpoint $w$ is not a $p_{1}$-up-chord, as $w$ is adjacent to $p_{1}$ in $P_{\rm up}$, and it is not a $p_{2}$-up-chord, as its non-pole endpoint $w$ would be closer to $p_{1}$ than $q_{\rm first}$ (paragraph after the facts on chords). So the implant on $w$ has an edge. In both cases, the $p_{1}$-up-door exists.

(b) By symmetry, we may assume that the exceptional door is an up-door. By \autoref{obs:implant_caterpillar}, its base $q$ is an up-colliding base, and, as in the proof of \autoref{obs:three_bulb_implants}, the implant on $q$ contains \raisebox{-.4ex}{\dispg{.6}{catobs2}} (two paths of length two that start at $q$) as a rooted minor. We contract $P_{\rm up}[p_{1},q]$ and $P_{\rm up}[q,p_{2}]$ to edges and replace the implant on $q$ by this rooted minor, which gives the 2-graph (Y) of \autoref{fig:pole_minors}. Suppose that $P_{\rm down}$ has a pencil or a strong door. As in the proof of \autoref{obs:doors_at_both_poles}, $P_{\rm down}$, with a down-chord or with a path of length two in the implant on a down-base, gives the 2-graph (C) or the 2-graph (S). For the union $H$ of (Y) and of this 2-graph, glued at the poles, $H^{\triangle}$ contains $\obspwpw{12-4-1}$ or $\obspwpw{14-3-2}$ as a minor, by the table in that proof, a contradiction.

(c) By \autoref{obs:doors_at_both_poles}, as both ${\bf B}$-paths have a strong door, no ${\bf B}$-path has, at each of the two poles, a pencil or a strong door that stays at this pole. If, for some $j\in[2]$, $P_{\rm up}$ has a $p_{j}$-up-pencil or a strong $p_{j}$-up-door that stays at $p_{j}$, let $i=j$; then, by \autoref{obs:doors_at_a_pole}, $P_{\rm down}$ has no $p_{i}$-down-pencil and no strong $p_{i}$-down-door that stays at $p_{i}$. Otherwise, if, for some $j\in[2]$, $P_{\rm down}$ has a $p_{j}$-down-pencil or a strong $p_{j}$-down-door that stays at $p_{j}$, let $i=3-j$, and otherwise let $i=1$. In all cases, ${\bf B}$ has no $p_{3-i}$-up-pencil, no strong $p_{3-i}$-up-door that stays at $p_{3-i}$, no $p_{i}$-down-pencil and no strong $p_{i}$-down-door that stays at $p_{i}$.
A lateral link of case~(i) gives a strong door that stays at its pole, so neither the $p_{3-i}$-up-lateral link nor the $p_{i}$-down-lateral link is of case~(i).
A strong door that does not stay at its pole collides with the door at the other pole, and the implant on their common base, which is not a lock, makes that door strong too (paragraph on strong doors and pencils at the poles). As $P_{\rm up}$ has a strong door and a strong $p_{3-i}$-up-door does not stay at $p_{3-i}$, the $p_{i}$-up-door is strong. In the same way, the $p_{3-i}$-down-door is strong.
Finally, let $v$ be an internal vertex of $P_{\rm up}$ other than the $p_{i}$-up-base, and suppose that the implant on $v$ is not a lock. By \autoref{obs:implant_lock}, $v$ is the $p_{3-i}$-up-base. Then the $p_{3-i}$-up-door exists and is strong, as the implant on its base is not a lock, and it does not collide with the $p_{i}$-up-door, as their bases are different. So it stays at $p_{3-i}$, a contradiction. In the same way, the implants on the internal vertices of $P_{\rm down}$ other than the $p_{3-i}$-down-base are locks.
\end{proof}

\subsection{Case I: 2-bulbs}\label{sec:bulbs_case_I}

\paragraph{Subcase I.\green{α}: ${\bf B}$ has no crossing link.}%

\subparagraph{I.\green{α}.1.}  Both ${\bf B}$-paths $P_{\rm up}$ and $P_{\rm down}$ are empty. In this case, either the poles are adjacent, or
both $P_{\rm up},P_{\rm down}$ have length $\geq 2$; in the second case we divide by 2 because of the up/down symmetry.

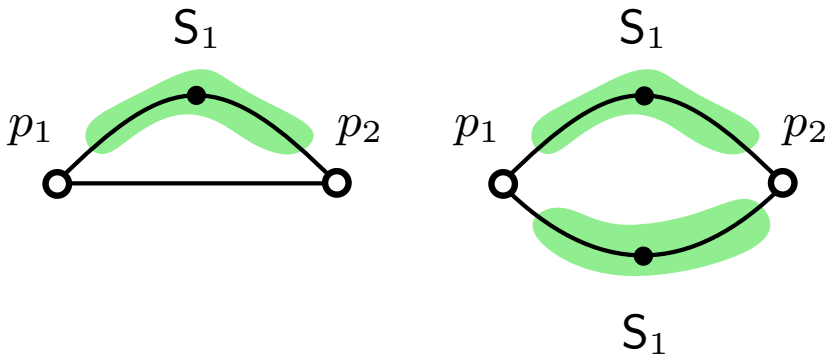
\casefig{\pwfigs{\pwcasescale}{IA1}}

\removed{{\bf I.\green{α}.1}}: $yy\genf{S}_{1}y+yy\frac{\genf{S}_{1}^{2}}{2}yy$.

\subparagraph{I.\green{α}.2.} Exactly one of the ${\bf B}$-paths is empty; exchanging the names of the ${\bf B}$-paths if necessary, we assume that it is $P_{\rm down}$.
We further distinguish the following cases:

\begin{enumerate}
	\item There is at least one pencil. As $P_{\rm down}$ is empty, every pencil is an up-pencil, so ${\bf B}$ is not up-collisional (the pencil lies between the two up-bases).
	\begin{enumerate}
		\item There are two up-pencils in ${\bf B}$.
		
		\begin{itemize}
			\item[(i)]  The $p_{1}$-up-pencil and the $p_{2}$-up-pencil do not collide.
			The generating function is%

			\casefig{\pwfigs{\pwcasescale}{IA21ai}}\removed{{\bf I.\green{α}.2.}1.a.i}: $\genf{S}\genf{D}\genf{S}\genf{P}\genf{H}\genf{S}\genf{P}\genf{H}\genf{S}\genf{D}$.
			
			\item[(ii)] The $p_{1}$-up-pencil and the $p_{2}$-up-pencil collide: the generating function is:
			
			\casefig{\pwfigs{\pwcasescale}{IA21aii}}\removed{{\bf I.\green{α}.2.}1.a.ii}: $\genf{S}\genf{D}\genf{S}\genf{P}\genf{H}\genf{P}\genf{S}\genf{D}$.
		\end{itemize}
		
		\item There is exactly one up-pencil. It is the $p_{1}$-up-pencil or, symmetrically, the $p_{2}$-up-pencil (the figure shows the first case). The generating function is
		
		\casefig{\pwfigs{\pwcasescale}{IA21b}}\removed{{\bf I.\green{α}.2.}1.b}: $2\genf{S}\genf{D}\genf{S}\genf{P}\genf{H}(\genf{S}\genf{D}+\genf{L}+\genf{R}_{1}y\genf{L})$.

The three summands of the last factor describe $P_{\rm up}$ between $q_{\rm last}$ and $p_{2}$: in $\genf{S}\genf{D}$, the $p_{2}$-up-lateral link does not end at $q_{\rm last}$; in $\genf{L}$, it ends at $q_{\rm last}$, and the implant on $q_{\rm last}$ is the lock counted by $\genf{H}$; in $\genf{R}_{1}y\genf{L}$, it ends at $q_{\rm last}$, and the implant on $q_{\rm last}$ is $\genf{H}y\genf{R}_{1}$, which is not a lock ($\genf{H}y\genf{R}_{1}=\genf{R}_{2}$). So, in the last two summands, $q_{\rm last}$ is the $p_{2}$-up-base. In $\genf{S}\genf{D}$, the $p_{2}$-up-door exists. Indeed, suppose that it does not exist. Then, by the definition of doors, the $p_{2}$-up-lateral link is an edge $p_{2}x$ given by case~(ii) of its definition, and the implant on $x$ has no edge. As $q_{\rm first}$ is an internal vertex of $P_{\rm up}$ at distance at least two from $p_{1}$ and has degree at least three in $B$, $x$ is not the only internal vertex of $P_{\rm up}$, and it is not the case that $P_{\rm up}$ has exactly two internal vertices and both have degree two in $B$; so $x$ has degree at least three in $B$, and, as the implant on $x$ has no edge, $x$ is an endpoint of a chord. This chord is an up-chord, as ${\bf B}$ has no crossing link and no horizontal chord and $P_{\rm down}$ is empty, and it is not a $p_{2}$-up-chord, as $x$ is adjacent to $p_{2}$ in $P_{\rm up}$. This chord is not in the $p_{1}$-up-lateral link, as the $p_{1}$-up-base is closer to $p_{1}$ than $q_{\rm first}$, and $q_{\rm first}$ is not farther from $p_{1}$ than $x$, the last internal vertex of $P_{\rm up}$. So $x$ is the endpoint of a $p_{1}$-up-link, and $x=q_{\rm last}$. Then the $p_{2}$-up-lateral link ends at $q_{\rm last}$, which is not the case in $\genf{S}\genf{D}$.
	\end{enumerate}
	
	\item  There is no pencil in ${\bf B}$. As $P_{\rm up}$ is not empty, it has a pencil or a strong door, by the argument given at the start of I.\green{α}.3 for $P_{\rm down}$; so at least one up-door is strong.
If $P_{\rm up}$ has length at least four, then both up-doors exist. Indeed, suppose that the $p_{i}$-up-door does not exist for some $i\in[2]$. Then, by the definition of doors, the $p_{i}$-up-lateral link is an edge $p_{i}x$ given by case~(ii) of its definition, and the implant on $x$ has no edge. As $P_{\rm up}$ has at least three internal vertices, $x$ has degree at least three in $B$, so $x$ is an endpoint of a chord. This chord is an up-chord, as ${\bf B}$ has no crossing link and no horizontal chord, and it is not a $p_{i}$-up-chord, as $x$ is adjacent to $p_{i}$ in $P_{\rm up}$. So it is a $p_{3-i}$-up-chord and, as ${\bf B}$ has no pencil, it is in the $p_{3-i}$-up-lateral link. Then $x$ is at distance two from $p_{3-i}$ in $P_{\rm up}$, and $P_{\rm up}$ has length three, a contradiction.
We distinguish cases by the length of $P_{\rm up}$.
	
	\begin{enumerate}
		\item $P_{\rm up}$ has length 2. In this case, ${\bf B}$ is up-collisional, and \autoref{obs:implant_caterpillar} permits the implant on the common neighbor of $p_{1}$ and $p_{2}$ in $P_{\rm up}$ to be a rooted double caterpillar (\autoref{obs:implant_double_caterpillar}) that is not a rooted caterpillar. As $P_{\rm up}$ is not empty, this implant is not a lock: it is a strong rooted double caterpillar or a rooted 2-caterpillar. This gives the generating function
		
		\casefig{\pwfigs{\pwcasescale}{IA22a}}
		\removed{{\bf I.\green{α}.2.}2.a}: $\genf{S}(\genf{Z}^*+\genf{R}_{2})y^2$.
		
		\item$P_{\rm up}$ has length 3.
		
		\begin{itemize}
			\item[(i)] ${\bf B}$ is not up-collisional. In this case the $p_{1}$-up-door and the $p_{2}$-up-door of ${\bf B}$ are both 1-doors and at least one of them is strong. Indeed, as there is no pencil, an up-chord would be contained in an up-lateral link of case~(i); the base of this lateral link would then be the internal vertex of $P_{\rm up}$ at distance two from its pole, which has degree at least three in $B$, so it would also be the base of the other up-lateral link. In the same way, if exactly one internal vertex of $P_{\rm up}$ had degree two in $B$, both up-lateral links would end at the other one. In both cases, ${\bf B}$ would be up-collisional. If both internal vertices had degree two, $P_{\rm up}$ would be empty. So both internal vertices of $P_{\rm up}$ have degree at least three in $B$, and they are the two up-bases. As $P_{\rm up}$ is not empty and ${\bf B}$ has no chord, the implant on one of them is not a lock.
			The generating function is:
			
			\casefig{\pwfigs{\pwcasescale}{IA22bi}}\removed{{\bf I.\green{α}.2.}2.b.i}: %
			$\genf{S}((\genf{R}_{2})^{2}+2 \genf{R}_{2} \genf{H}_1)y^3$.
			
			\item[(ii)] ${\bf B}$ is up-collisional. Then exactly one internal vertex of $P_{\rm up}$ has degree two in $B$. This vertex is either a neighbor of  $p_{1}$ or, symmetrically, a neighbor of $p_{2}$. In the figures we depict the first case.
			
			\begin{itemize}
				\item  If the $p_{1}$-up-lateral link is not  a path of length 2, then the
				generating function is
				
				\casefig{\pwfigs{\pwcasescale}{IA22biix}}%
				\removed{{\bf I.\green{α}.2.}2.b.ii.x}: $2\genf{S}\genf{L^*}\genf{Z}y$.
				
				\item If the $p_{1}$-up-lateral link is a path of length 2, then  the
				generating function is
				
				\casefig{\pwfigs{\pwcasescale}{IA22biixx}}
				\removed{{\bf I.\green{α}.2.}2.b.ii.xx}: $2\genf{S}x(\genf{R}_{2}+\genf{Z}^*)y^3$.
				
			\end{itemize}
		\end{itemize}
		
		\item $P_{\rm up}$ has length 4.
		
		\begin{itemize}
			\item[(i)]  ${\bf B}$ is not up-collisional. So the up-doors are not both 2-doors, as the base of a 2-door is at distance two from its pole in $P_{\rm up}$.
			\begin{itemize}
				\item both up-doors are 1-doors, and at least one of them is strong. The
				generating function is
				
				\casefig{\pwfigs{\pwcasescale}{IA22cix}}
				
				\removed{{\bf I.\green{α}.2.}2.c.i.x}:  $\genf{S}\genf{H}((\genf{D}_{1}^{*})^2y^2+2\genf{D}_{1}^*\genf{H}_{1}y^3)$.
				
				\item  one up-door is a 1-door and the other is a 2-door.
				In the figure we depict the case where the $p_{1}$-up-door is a $1$-door. The  generating function is
				
				\casefig{\pwfigs{\pwcasescale}{IA22cixx}}
				\removed{{\bf I.\green{α}.2.}2.c.i.xx}: $2\genf{S}\genf{D}_{1}^{*}\genf{D}_{2}y+2\genf{S}\genf{H}_{1}\genf{D}_{2}^*y^2$.
				
				The first summand counts the case where the 1-door is strong, and the second counts the case where the 1-door is not strong.
			\end{itemize}

			\item[(ii)] ${\bf B}$ is  up-collisional. Then the common base of the two up-doors is the middle vertex of $P_{\rm up}$, as each base is at distance at most two from its pole, so the two colliding up-doors are 2-doors.
			
			\begin{itemize}
				\item both up-lateral links are  paths of length 2:
				
				\casefig{\pwfigs{\pwcasescale}{IA22ciix}}\removed{{\bf I.\green{α}.2.}2.c.ii.x}: {$\genf{S}x^2(\genf{R}_{2}+\genf{Z}^*)y^4$}.
				
				\item only one of the up-lateral links is a path of length 2 (the figure depicts the case where this path is the $p_{2}$-up-lateral link):
				
				\casefig{\pwfigs{\pwcasescale}{IA22ciixx}}
				\removed{{\bf I.\green{α}.2.}2.c.ii.xx}:
				$2\genf{S}\genf{L}^{*}\genf{Z}xy^2$.
				
				\item neither up-lateral link is a path of length 2:
				
				\casefig{\pwfigs{\pwcasescale}{IA22ciixxx}}
				\removed{{\bf I.\green{α}.2.}2.c.ii.xxx}: $\genf{S}(\genf{L}^{*})^2\genf{Z}$.
				
			\end{itemize}
		\end{itemize}
		
		\item $P_{\rm up}$ has length $\geq 5$. In this case ${\bf B}$ is not up-collisional.
		
		\begin{itemize}
			\item[(i)] If the two up-doors are 1-doors:
			
			\casefig{\pwfigs{\pwcasescale}{IA22di}}\removed{{\bf I.\green{α}.2.}2.d.i}: $\genf{S}y\genf{S}_{2}y((\genf{D}_{1}^{*})^2+2\genf{D}_{1}^*\genf{H}_{1}y)$.
			
			\item[(ii)]  If one up-door is a 1-door and the other is a 2-door (in the figure we depict the case where the $p_{1}$-up-door is a 1-door):
			
			\casefig{\pwfigs{\pwcasescale}{IA22dii}}\removed{{\bf I.\green{α}.2.}2.d.ii}: $2\genf{S}\genf{S}_{1}y^2(\genf{D}_{1}^{*}\genf{D}_{2}+\genf{H}_{1}\genf{D}_{2}^*y)$.
			
			The first summand counts the case where the 1-door is strong, and the second counts the case where the 1-door is not strong.
			
			\item[(iii)] If  both up-doors are 2-doors:
			
			\casefig{\pwfigs{\pwcasescale}{IA22diii}}\removed{{\bf I.\green{α}.2.}2.d.iii}:  $\genf{S}\genf{S}((\genf{D}_{2}^{*})^{2}+2\genf{D}_{2}^{*}x\genf{H}y^2)$.
			
		\end{itemize}
	\end{enumerate}
\end{enumerate}

\subparagraph{I.\green{α}.3.} Both ${\bf B}$-paths are non-empty. Then each ${\bf B}$-path has a pencil or a strong door. Indeed, $P_{\rm down}$ is not empty, so it has an internal vertex $v$ such that the implant on $v$ is not a lock, or $v$ is incident with an edge of the central block that is not an edge of $P_{\rm down}$. In the first case, $v$ is a down-base (\autoref{obs:implant_lock}), and the door with base $v$ is strong. In the second case, the edge belongs to a chord with endpoint $v$; this chord is not a crossing chord, as ${\bf B}$ has no crossing link, and not a horizontal chord, so it is a $p_{j}$-down-chord for some $j\in[2]$. It is contained in a $p_{j}$-down-link, and then ${\bf B}$ has a $p_{j}$-down-pencil, or in the $p_{j}$-down-lateral link, which is then of case~(i), and then the $p_{j}$-down-door is strong. The same holds for $P_{\rm up}$. So, by \autoref{obs:two_paths_doors}(b), all doors of ${\bf B}$ are normal (see the obstructions $\obspwpw{12-4-1}$ and $\obspwpw{14-3-2}$).



\begin{enumerate}
	
	\item ${\bf B}$ has two pencils.
	By \autoref{obs:two_pencils}, the two pencils are at different poles. They are not both up-pencils: otherwise, by \autoref{obs:doors_at_both_poles}, ${\bf B}$ has no down-pencil and no strong down-door, but $P_{\rm down}$ has a pencil or a strong door. In the same way, the two pencils are not both down-pencils. So there is some $i\in[2]$ such that ${\bf B}$ has a $p_{i}$-up-pencil and a $p_{3-i}$-down-pencil. Exchanging the names of the ${\bf B}$-paths if necessary, we assume that $i=1$, as in the figure.
	The bulb ${\bf B}$ is neither up-collisional nor down-collisional.
	By \autoref{obs:two_paths_doors}(a), the $p_{1}$-up-door and the $p_{2}$-down-door exist.
	The $p_{2}$-up-door and the $p_{1}$-down-door do not always exist. This does not affect the generating function: the subpath of $P_{\rm up}$ from the vertex $q_{\rm last}$ of the $p_{1}$-up-pencil to $p_{2}$, and the subpath of $P_{\rm down}$ from $p_{1}$ to the vertex $q_{\rm last}$ of the $p_{2}$-down-pencil, with the implants on their internal vertices, are counted in sequences $\genf{S}$ of the figure.
	The $p_{2}$-up-lateral link is not of case~(i), and the implant on the $p_{2}$-up-base is a lock. Otherwise, the $p_{2}$-up-door exists and is strong. It does not collide with the $p_{1}$-up-door, because the $p_{1}$-up-pencil lies between their bases, so it stays at $p_{2}$, and, by \autoref{obs:doors_at_both_poles}, ${\bf B}$ has no down-pencil (see the obstructions $\obspwpw{6-4-1}$, $\obspwpw{8-3-1}$ and $\obspwpw{12-4-1}$), a contradiction. In the same way, the $p_{1}$-down-lateral link is not of case~(i), and the implant on the $p_{1}$-down-base is a lock. So, as ${\bf B}$ has no $p_{2}$-up-pencil and no $p_{1}$-down-pencil, it has no $p_{2}$-up-chord and no $p_{1}$-down-chord (\autoref{lem:pole_minors}(b)), and, by \autoref{obs:implant_lock}, the implant on every internal vertex of $P_{\rm up}$ other than the $p_{1}$-up-base, and on every internal vertex of $P_{\rm down}$ other than the $p_{2}$-down-base, is a lock.

	\casefig{\pwfigs{\pwcasescale}{IA31}}

  This yields the generating function
	 \removed{{\bf I.\green{α}.3}.1}: $(\genf{D}\genf{S}\genf{P}\genf{H}\genf{S})^2$.
	
	\item ${\bf B}$ has exactly one pencil. Exchanging the names of the ${\bf B}$-paths if necessary, we assume that it is an up-pencil. It is the $p_{1}$-up-pencil or the $p_{2}$-up-pencil, and we depict the first case in the figure.
	As $P_{\rm down}$ has no pencil, it has a strong door (see the beginning of I.\green{α}.3).
	By \autoref{obs:doors_at_a_pole}, no strong $p_{1}$-down-door stays at $p_{1}$. So the $p_{2}$-down-door is strong: if the $p_{1}$-down-door is strong, it collides with the $p_{2}$-down-door, and the implant on their common base is not a lock. The $p_{1}$-down-lateral link is not of case~(i), as a lateral link of case~(i) gives a strong door that stays at its pole; as $P_{\rm down}$ has no pencil, ${\bf B}$ has no $p_{1}$-down-chord, and every $p_{2}$-down-chord is in the $p_{2}$-down-lateral link. The implant on every internal vertex of $P_{\rm down}$ other than the $p_{2}$-down-base is a lock: on a vertex that is not a down-base, by \autoref{obs:implant_lock}; and on the $p_{1}$-down-base, because otherwise the $p_{1}$-down-door is strong, so it collides with the $p_{2}$-down-door and its base is the $p_{2}$-down-base. So the subpath of $P_{\rm down}$ from $p_{1}$ to the $p_{2}$-down-base, with the implants on its internal vertices, is a sequence of locks ($\genf{S}$), followed by the strong $p_{2}$-down-door ($\genf{D}^{*}$).
	The $p_{2}$-up-door, if it exists, does not collide with the $p_{1}$-up-door, because the pencil lies between their bases. By \autoref{obs:doors_at_both_poles}, as $P_{\rm down}$ has a strong door, ${\bf B}$ has no strong $p_{2}$-up-door that stays at $p_{2}$; so ${\bf B}$ has no strong $p_{2}$-up-door: the $p_{2}$-up-lateral link is not of case~(i), and the implant on the $p_{2}$-up-base is a lock. Hence ${\bf B}$ has no $p_{2}$-up-chord (\autoref{lem:pole_minors}(b)), and the implants on the internal vertices of $P_{\rm up}$ other than the $p_{1}$-up-base are locks (\autoref{obs:implant_lock}).
	The factor 2 is for the pole of the pencil. This gives the generating function
	
	\casefig{\pwfigs{\pwcasescale}{IA32}}\removed{{\bf I.\green{α}.3}.2}: $2\genf{S}\genf{D}\genf{P}\genf{H}\genf{S}\genf{S}\genf{D}^*$.
	
	\item ${\bf B}$ has no pencils. So each ${\bf B}$-path has a strong door, and, by \autoref{obs:two_paths_doors}(c), there is an $i\in[2]$ such that the $p_{i}$-up-door and the $p_{3-i}$-down-door are strong, neither the $p_{3-i}$-up-lateral link nor the $p_{i}$-down-lateral link is of case~(i), and the implants on the internal vertices of $P_{\rm up}$ other than the $p_{i}$-up-base, and on the internal vertices of $P_{\rm down}$ other than the $p_{3-i}$-down-base, are locks.
	So the subpath of $P_{\rm up}$ from the $p_{i}$-up-base to $p_{3-i}$ and the subpath of $P_{\rm down}$ from $p_{i}$ to the $p_{3-i}$-down-base, with the implants on their internal vertices, are sequences of locks, and their internal vertices are not endpoints of chords. Exchanging the names of the ${\bf B}$-paths if necessary, we assume that $i=1$, as in the figure.
	For fixed names of the ${\bf B}$-paths, the product $(\genf{D}^*\genf{S})^2$ counts ${\bf B}$ once for each value of $i$ for which ${\bf B}$ has the form shown in the figure. Both values are possible exactly when each ${\bf B}$-path consists of a lateral link from $p_{1}$ to a vertex $q$, the implant on $q$, which is a rooted 2-caterpillar, and a lateral link from $q$ to $p_{2}$, where both lateral links are edges or paths of length two whose middle vertex has degree two in $B$. Indeed, suppose that both values are possible. Then no lateral link is of case~(i), so the implants on the bases of the strong doors are not locks. For each value of $i$, only one internal vertex of each ${\bf B}$-path can have an implant that is not a lock. So the two bases of each ${\bf B}$-path are equal. Such a ${\bf B}$-path has generating function $(y+xy^2)^2\genf{R}_{2}$, and the bulbs that are counted twice have generating function $\frac{1}{2}(y+xy^2)^4\genf{R}_{2}^2$, where the factor $\frac{1}{2}$ is for the up/down symmetry.
	This yields the generating function

	\casefig{\pwfigs{\pwcasescale}{IA33}}\removed{{\bf I.\green{α}.3}.3}: $(\genf{D}^*\genf{S})^2-\frac{1}{2}(y+xy^2)^4\genf{R}_{2}^2$.
	
\end{enumerate}

\paragraph{Subcase I.\magenta{β}: The bulb ${\bf B}$ has a crossing link.}
Let ${\bf L}$ and ${\bf L}'$ be two crossing links of ${\bf B}$ such that no crossing link lies between them. They form a \emph{down triangle} $\triangledown$ if they have the same endpoint on $P_{\rm up}$ (so the triangle has two vertices on $P_{\rm down}$), an \emph{up triangle} $\triangleup$ if they have the same endpoint on $P_{\rm down}$, and a \emph{square} $\square$ if their endpoints are different on both ${\bf B}$-paths. The generating functions of the triangles are $\triangleup,\triangledown=\genf{S}\genf{L}\genf{H}$, where $\genf{S}$ counts the subpath, with the locks on its internal vertices, between the two vertices of the triangle on one ${\bf B}$-path, $\genf{H}$ counts the right one of these two vertices and the lock on it (the left one is counted before), and $\genf{L}$ counts the link on the right. The generating function of the square is $\square=(\genf{S}\genf{H})^2\genf{L}$, where each factor $\genf{S}\genf{H}$ counts, on one ${\bf B}$-path, the subpath from the left vertex of the square to the right one, with the locks on its internal vertices, and the right vertex with the lock on it, and $\genf{L}$ counts the link on the right.
The implants on the internal vertices of these subpaths are locks, for the following reason. Let $v$ be the endpoint of a crossing link on $P_{\rm up}$, and let $i\in[2]$. The vertices of $P_{\rm up}$ strictly between $p_{i}$ and the $p_{i}$-up-base have degree two in $B$, and $v$ has degree at least three in $B$, so the $p_{i}$-up-base is $v$ or lies between $p_{i}$ and $v$. Hence no vertex of $P_{\rm up}$ strictly between the endpoints of two crossing links is a base, and the implant on it is a lock by \autoref{obs:implant_lock}. No up-chord ends at such a vertex either, because an up-chord with endpoint $p_{i}$ ends at the $p_{i}$-up-base or is in the $p_{i}$-up-pencil, and every crossing link is parallel to this pencil. The same holds for $P_{\rm down}$.
We also set  $\genf{F}=\seq(\square+\triangledown+\triangleup)$ and we denote it by \pwfigh{.5cm}{seqff}.
The crossing link of ${\bf B}$ whose endpoints are closest to $p_{1}$ is called the \emph{leftmost crossing link}
of ${\bf B}$, and the crossing link of ${\bf B}$ whose endpoints are closest to $p_{2}$ is called the \emph{rightmost crossing link}
of ${\bf B}$. \medskip

We distinguish the following cases:

\subparagraph{I.\magenta{β}.1.} No ${\bf B}$-path has a strong door. So both ${\bf B}$-paths are locky, that is, the implants on their internal vertices are locks. No lateral link is of case~(i), as a lateral link of case~(i) gives a strong door; so every up-chord and every down-chord is in a pencil.

\begin{enumerate}
	\item ${\bf B}$ has no pencils. Without the factor $\frac{1}{2}$, the expression below counts each such bulb twice, once for each choice of which ${\bf B}$-path is $P_{\rm up}$. The generating function is
	
	\casefig{\pwfigs{\pwcasescale}{IB11}}\removed{{\bf I.\magenta{β}.1}.1}: ${\frac{1}{2}}(y\genf{S}_{1})^2\genf{L}\genf{F}\genf{S}^2$.
	
	\item ${\bf B}$ has exactly one pencil. Exchanging the names of the ${\bf B}$-paths if necessary, we assume that it is an up-pencil. It is the $p_{1}$-up-pencil or the $p_{2}$-up-pencil (hence the factor 2), and in the figures we assume that it is the $p_{1}$-up-pencil.
	
	\begin{itemize}
		\item[(a)] The $p_{1}$-up-pencil and the leftmost crossing link do not collide. The generating function is
		
		\casefig{\pwfigs{\pwcasescale}{IB12a}}\removed{{\bf I.\magenta{β}.1}.2.a}: $2\genf{S}_{1}y^2\genf{{D_{0}S}}\genf{P}\genf{H}\genf{S}_{1}\genf{L}\genf{F}\genf{S}^2$.
		
		\item[(b)] The $p_{1}$-up-pencil and the leftmost crossing link collide. The generating function is
		
		\casefig{\pwfigs{\pwcasescale}{IB12b}}\removed{{\bf I.\magenta{β}.1}.2.b}: $2y\genf{S}_{1}\genf{{D}_{0}}\genf{S}\genf{P}\genf{H}\genf{L}\genf{F}\genf{S}^2$.
	\end{itemize}
	
	\item ${\bf B}$ has two pencils:
	
	\begin{itemize}
		\item[(a)] Both pencils are on the same ${\bf B}$-path. Exchanging the names of the ${\bf B}$-paths if necessary, we assume that they are the $p_{1}$-up-pencil and the $p_{2}$-up-pencil.
		\begin{itemize}
			
			\item[(i)] The two up-pencils collide. Then they have the same vertex $q_{\rm last}$, because the non-pole endpoints of the $p_{1}$-up-chords are at least as close to $p_{1}$ in $P_{\rm up}$ as those of the $p_{2}$-up-chords (\autoref{sec:central_block}), and, as every crossing link is parallel to both pencils, every crossing link ends at this vertex on $P_{\rm up}$. The generating function is
			
			\casefig{\pwfigs{\pwcasescale}{IB13ai}}\removed{{\bf I.\magenta{β}.1}.3.a.i}: $\genf{{(D_0S)}}^2\genf{P}\genf{H}\genf{P} \cdot \seq_{\geq 1}(\genf{L}\genf{H}\genf{S})\genf{S}$.
			
			\item[(ii)] The two up-pencils do not collide. In this case we set \[\genf{F}_{1}=\seq(\triangledown)(\square+\triangleup)\genf{F}=\genf{F}-\seq(\triangledown),\] which counts the \emph{1-zones}, that is, the zones in which the leftmost and the rightmost crossing links have different endpoints on $P_{\rm up}$, and we further distinguish three cases.
			\begin{itemize}
				\item No crossing link collides with a pencil. The generating function is
				
				\casefig{\pwfigs{\pwcasescale}{IB13aiix}}\removed{{\bf I.\magenta{β}.1}.3.a.ii.x}: $\genf{S}_1y\genf{{D_0S}}\genf{P}\genf{H}y\genf{S}_{1}\genf{L}\genf{F}\genf{S}\genf{H}\genf{P}\genf{{SD_{0}}}\genf{S}$.
				
				\item Exactly one pencil collides with a crossing link: the $p_{1}$-up-pencil with the leftmost one, or the $p_{2}$-up-pencil with the rightmost one (the figure shows the first case; hence the factor 2). The generating function is
				
				\casefig{\pwfigs{\pwcasescale}{IB13aiixx}}\removed{{\bf I.\magenta{β}.1}.3.a.ii.xx}: $2\genf{S}_{1}y\genf{{D_{0}S}}\genf{P}\genf{H}\genf{L}\genf{F}\genf{S}\genf{H}\genf{P}\genf{{SD_0}}\genf{S}$.
				\item Each pencil collides with a crossing link.  The generating function is
				
				\casefig{\pwfigs{\pwcasescale}{IB13aiixxx}}\removed{{\bf I.\magenta{β}.1}.3.a.ii.xxx}: $\genf{S_1}y\genf{{D_0S}}\genf{P}\genf{H}\genf{L}\genf{F}_{1}\genf{P}\genf{{SD_0}}\genf{S}$.
			\end{itemize}
		\end{itemize}
		
		\item[(b)] There is some $i\in[2]$ such that there is a $p_{i}$-up-pencil and a $p_{3-i}$-down-pencil. Exchanging the names of the ${\bf B}$-paths if necessary, we assume that $i=1$, as in the figure.
		We set $\genf{F}^+=\seq_{\geq 1}(\square+\triangledown+\triangleup)$, which counts the \emph{$+$-zones}, that is, the zones with at least two crossing links, and we distinguish the following cases.
		\begin{itemize}
			\item[(i)] No crossing link collides with a pencil.  The generating function is
			
			\casefig{\pwfigs{\pwcasescale}{IB13bi}}\removed{{\bf I.\magenta{β}.1}.3.b.i}: $\genf{S}_{1}y\genf{{D_0S}}\genf{P}\genf{H}y\genf{S}_{1}\genf{L}\genf{F}\genf{S}\genf{P}\genf{H}\genf{{SD_0}}\genf{S}$.
			
			\item[(ii)] Exactly one pencil collides with a crossing link. This can be either the $p_{1}$-up-pencil or the $p_{2}$-down-pencil, and in the figure we depict the first case.  The generating function is

			\casefig{\pwfigs{\pwcasescale}{IB13bii}}\removed{{\bf I.\magenta{β}.1}.3.b.ii}: $2\genf{S}_{1}y\genf{{D_0S}}\genf{P}\genf{H}\genf{L}\genf{F}\genf{S}\genf{P}\genf{H}\genf{{SD_0}}\genf{S}$.
			
			\item[(iii)] Each pencil collides with a crossing link, and ${\bf B}$ has at least two crossing links. The generating function is
			
			\casefig{\pwfigs{\pwcasescale}{IB13biii}}\removed{{\bf I.\magenta{β}.1}.3.b.iii}: $\genf{S}_{1}y\genf{{D_0S}}\genf{P}\genf{H}\genf{L}\genf{F}^{+}\genf{P}\genf{{SD_0}}\genf{S}$.
			
			\item[(iv)] Each pencil collides with a crossing link, and ${\bf B}$ has only one crossing link. The generating function is
			
			\casefig{\pwfigs{\pwcasescale}{IB13biv}}\removed{{\bf I.\magenta{β}.1}.3.b.iv}: $\genf{S}_{1}y\genf{{D_0S}}\genf{P}\genf{H}\genf{L}\genf{P}\genf{{SD_0}}\genf{S}$.
			
		\end{itemize}
	\end{itemize}
\end{enumerate}

\subparagraph{I.\magenta{β}.2.}  Exactly one ${\bf B}$-path has a strong door, and we choose the names of the ${\bf B}$-paths so that it is the up-path. So the down-path has no strong door, and it is locky; as in I.\magenta{β}.1, every down-chord is in a down-pencil. An exceptional up-door collides with the other up-door (\autoref{obs:implant_caterpillar}), and then both up-doors are strong, because the implant on their common base is not a lock. If ${\bf B}$ has an up-pencil, the two up-bases are different (see the paragraph on pencils), so the up-doors do not collide; if ${\bf B}$ has a down-pencil, the up-doors are normal by \autoref{obs:two_paths_doors}(b). If ${\bf B}$ has no pencil and the up-doors collide, every crossing link ends at their common base (see case~1 below). So the up-doors are normal in all cases below except 1.(e).(ii). %

\begin{enumerate}
	\item ${\bf B}$ has no pencils. If the two up-doors collide, every crossing link ends at their common base, as the other internal vertices of $P_{\rm up}$ are internal vertices of up-lateral links and have degree two in $B$.
	\begin{itemize}
		\item[(a)] Exactly one up-door is strong, and it does not collide with a crossing link. This can be either the $p_{1}$-up-door or the $p_{2}$-up-door.  In the figure we depict the first case. The generating function is
		
		\casefig{\pwfigs{\pwcasescale}{IB21a}}\removed{{\bf I.\magenta{β}.2}.1.a}:  $2\genf{S}_{1}y\genf{D}^*\genf{S}_{1}y\genf{L}\genf{F}\genf{S}^2$.
		
		\item[(b)] Exactly one up-door is strong, and it collides with a
		crossing link. This can be either the $p_{1}$-up-door or the $p_{2}$-up-door.  In the figure we depict the first case.
		
		\begin{itemize}
			\item[(i)] The implant on the base of the strong door is a lock.
			
			\casefig{\pwfigs{\pwcasescale}{IB21bi}}\removed{{\bf I.\magenta{β}.2}.1.b.i}: $2\genf{S}_{1}y\genf{L}^{*}\genf{H}\genf{L}\genf{F}\genf{S}^2$.
			
			\item[(ii)] The implant on the base of the strong door is not a lock, and some crossing link does not end at the base. The lateral link of the strong door is counted by $\genf{L}$. The generating function is

			\casefig{\pwfigs{\pwcasescale}{IB21bii}}\removed{{\bf I.\magenta{β}.2}.1.b.ii}: $2\genf{S}_{1}y\genf{L}\genf{R}_{2}\genf{L}\genf{F}_{1}\genf{S}^2$.
			
			\item[(iii)] The implant on the base of the strong door is not a lock, and every crossing link ends at the base; this includes the case where ${\bf B}$ has only one crossing link. As in (ii), the lateral link of the strong door is counted by $\genf{L}$. The subpath of $P_{\rm up}$ from the base to $p_{2}$ is neither an edge nor a path of length two whose middle vertex has degree two in $B$, as otherwise the $p_{2}$-up-door is strong too (case~(e)). If this subpath has length two, its middle vertex is not an endpoint of a chord, so the implant on this vertex has an edge, and it is a 1-lock. This gives the factor $y\genf{S}_{2}y+y\genf{H}_{1}y$. The generating function is
			
			\casefig{\pwfigs{\pwcasescale}{IB21biii}}\removed{{\bf I.\magenta{β}.2}.1.b.iii}: $2\genf{S}_{1}y\genf{L}\genf{R}_2\genf{L} \cdot \seq(\genf{S}\genf{L}\genf{H})(y\genf{S}_{2}y+y\genf{H}_{1}y)\genf{S}$.
			
		\end{itemize}
		
		\item[(c)] Both doors are strong, and neither of them collides with a crossing link.  The generating function is
		
		\casefig{\pwfigs{\pwcasescale}{IB21c}}\removed{{\bf I.\magenta{β}.2}.1.c}: $\genf{S}_{1}y\genf{D}^*\genf{S}_{1}y\genf{L}\genf{F}\genf{S}\genf{D}^*\genf{S}$.
		
		\item[(d)] Both doors  are strong and exactly one of them collides with a crossing link. In the figure we depict the case where the $p_{1}$-up-door collides with a crossing link.  The generating function is
		
		\casefig{\pwfigs{\pwcasescale}{IB21d}}\removed{{\bf I.\magenta{β}.2}.1.d}: $2\genf{D}^*\genf{S}_{1}y\genf{L}\genf{F}\genf{S}\genf{D}^*\genf{S}$.
		
		\item[(e)]  Both doors are strong  and  both of them collide with a crossing link.
		\begin{itemize}
			\item[(i)] The two doors do not collide. The lock on the $p_{2}$-up-base is counted by $\genf{F}_{1}$. As $\genf{R}_{2}=\genf{H}y\genf{R}_{1}$, the term $\genf{L}y\genf{R}_{1}$ counts the $p_{2}$-up-doors whose implant is not a lock, which are strong for every lateral link, and the term $\genf{L}^{*}$ counts the strong $p_{2}$-up-doors whose implant is a lock. As $\genf{L}=y+xy^{2}+\genf{L}^{*}$, the sum of these two terms is $\genf{L}^{*}(1+y\genf{R}_{1})+y\genf{R}_{1}y+y\genf{R}_{1}xy^{2}$; this expression is used in several cases below. The generating function is

			\casefig{\pwfigs{\pwcasescale}{IB21ei}}\removed{{\bf I.\magenta{β}.2}.1.e.i}: $\genf{D}^*\genf{S}_{1}y\genf{L}\genf{F}_{1}
			{(\genf{L}y\genf{R}_1+\genf{L}^*)}\genf{S}$.
			
			\item[(ii)] The two doors collide. If the implant on the common base is not a lock, both doors are strong for all lateral links; if it is a lock, both lateral links are strong links. The generating function is
			
			\casefig{\pwfigs{\pwcasescale}{IB21eii}}\removed{{\bf I.\magenta{β}.2}.1.e.ii}: $\genf{S}\big((\genf{R}_{2}+\genf{Z}^*)\genf{L}^{2}+\genf{H}(\genf{L}^*)^2\big) \cdot \seq_{\geq 1}(\genf{L}\genf{H}\genf{S})$.
			
		\end{itemize}
		
		\medskip
	\end{itemize}
	
	\item ${\bf B}$ has one pencil. In cases (a) and (b), the pencil is on the up-path. It is the $p_{1}$-up-pencil or the $p_{2}$-up-pencil, and the figures show the case of the $p_{1}$-up-pencil. As the up-path has a strong door, the $p_{1}$-up-door is strong when the $p_{2}$-up-door is not. In case (c), the pencil is on the down-path.
	
	\begin{itemize}
		\item[(a)] The pencil and the leftmost crossing link do not collide.
		
		\begin{itemize}
			\item[(i)] The $p_{2}$-up-base is not an endpoint of the rightmost crossing link.
			\begin{itemize}
				\item The $p_{2}$-up-door is not strong.
				The generating function is

				\casefig{\pwfigs{\pwcasescale}{IB22aix}}\removed{{\bf I.\magenta{β}.2}.2.a.i.x}:  $2\genf{S}_{1}y\genf{D}^*\genf{S}\genf{P}\genf{S}_1y\genf{H}\genf{L}\genf{F}(y^2\genf{H}_{1}+y^2\genf{S}_2)\genf{S}$.

				The factor $y^{2}\genf{H}_{1}+y^{2}\genf{S}_{2}$, here and in (b).(i), counts the subpath of $P_{\rm up}$ from the endpoint of the rightmost crossing link to $p_{2}$. This subpath is neither an edge nor a path of length two whose middle vertex has degree two in $B$, as otherwise the endpoint of the rightmost crossing link is the $p_{2}$-up-base. If it has length two, the implant on its middle vertex is a 1-lock, as in 1.(b).(iii).
				
				\item The $p_{2}$-up-door is strong.  The generating function is

				\casefig{\pwfigs{\pwcasescale}{IB22aixx}}\removed{{\bf I.\magenta{β}.2}.2.a.i.xx}:  $2\genf{S}_{1}y\genf{D}\genf{S}\genf{P}\genf{S}_{1}y\genf{H}\genf{L}\genf{F}\genf{S}\genf{D}^*\genf{S}$.
			\end{itemize}
			
			\item[(ii)] The $p_{2}$-up-base is an endpoint of the rightmost crossing link.
			
			\begin{itemize}
				\item The $p_{2}$-up-door is not strong. The generating function is
				
				\casefig{\pwfigs{\pwcasescale}{IB22aiix}}\removed{{\bf I.\magenta{β}.2}.2.a.ii.x}:  $2\genf{S}_{1}y\genf{D}^*\genf{S}\genf{P}\genf{S}_{1}y\genf{H}\genf{L}\genf{F}{(y+xy^2)}\genf{S}$.
				
				\item The $p_{2}$-up-door is strong. The generating function is
				
				\casefig{\pwfigs{\pwcasescale}{IB22aiixx}}\removed{{\bf I.\magenta{β}.2}.2.a.ii.xx}:  $2\genf{S}_{1}y\genf{D}\genf{S}\genf{P}\genf{S}_{1}y\genf{H}\genf{L}\genf{F}{(\genf{L}^*(1+y\genf{R}_1)+y\genf{R}_1y+y\genf{R}_1xy^2)}\genf{S}$.
				
			\end{itemize}
		\end{itemize}
		
		\item [(b)] The pencil and the leftmost crossing link collide.
		
		\begin{itemize}
			\item[(i)] The $p_{2}$-up-base is not an endpoint of the rightmost crossing link.
			\begin{itemize}
				\item The $p_{2}$-up-door is not strong. The generating function is

				\casefig{\pwfigs{\pwcasescale}{IB22bix}}\removed{{\bf I.\magenta{β}.2}.2.b.i.x}: $2\genf{S}_{1}y\genf{D}^*\genf{S}\genf{P}\genf{H}\genf{L}\genf{F}(y^2\genf{H}_{1}+y^2\genf{S}_2)\genf{S}$.
				
				\item The $p_{2}$-up-door is strong.  The generating function is

				\casefig{\pwfigs{\pwcasescale}{IB22bixx}}\removed{{\bf I.\magenta{β}.2}.2.b.i.xx}: $2\genf{S}_{1}y\genf{D}\genf{S}\genf{P}\genf{H}\genf{L}\genf{F}\genf{S}\genf{D}^*\genf{S}$.
			\end{itemize}
			
			\item[(ii)] The $p_{2}$-up-base is an endpoint of the rightmost crossing link.
			
			\begin{itemize}
				\item The $p_{2}$-up-door is not strong. The generating function is
				
				\casefig{\pwfigs{\pwcasescale}{IB22biix}}\removed{{\bf I.\magenta{β}.2}.2.b.ii.x}:  $2\genf{S}_{1}y\genf{D}^*\genf{S}\genf{P}\genf{H}\genf{L}\genf{F}{(y+xy^2)}\genf{S}$.
				
				\item The $p_{2}$-up-door is strong. The generating function is
				
				\casefig{\pwfigs{\pwcasescale}{IB22biixx}}\removed{{\bf I.\magenta{β}.2}.2.b.ii.xx}: $2\genf{S}_{1}y\genf{D}\genf{S}\genf{P}\genf{H}\genf{L}\genf{F}{(\genf{L}^*(1+y\genf{R}_1)+y\genf{R}_1y+y\genf{R}_1xy^2)}\genf{S}$.
				
			\end{itemize}

		\end{itemize}

		\item[(c)] The pencil is on the down-path. It is the $p_{2}$-down-pencil or the $p_{1}$-down-pencil (hence the factor 2), and we treat the first case, which the figures show. Then the $p_{1}$-up-door is strong. Indeed, the up-path has a strong door. By \autoref{obs:doors_at_a_pole}, a strong $p_{2}$-up-door does not stay at $p_{2}$; so it collides with the $p_{1}$-up-door, and it is strong only because of the implant on their common base, which is also part of the $p_{1}$-up-door. For the same reason, the $p_{2}$-up-lateral link is not of case~(i), and the implant on the $p_{2}$-up-base is a lock if this base is not the $p_{1}$-up-base. So, by \autoref{obs:implant_lock}, the implants on all internal vertices of $P_{\rm up}$ other than the $p_{1}$-up-base are locks, and the subpath of $P_{\rm up}$ from the endpoint of the rightmost crossing link to $p_{2}$, with the implants on its internal vertices, is a sequence of locks. By \autoref{obs:two_paths_doors}(b), as $P_{\rm down}$ has a pencil, the doors of $P_{\rm up}$ are normal, so the implant on the $p_{1}$-up-base is a rooted caterpillar. The $p_{2}$-down-door exists (\autoref{obs:two_paths_doors}(a)), and it is trivial, as $P_{\rm down}$ has no strong door.

		\begin{itemize}
			\item[(i)] The $p_{1}$-up-door does not collide with the leftmost crossing link, and the pencil does not collide with the rightmost crossing link. The generating function is

			\casefig{\pwfigs{\pwcasescale}{IB22ci}}\removed{{\bf I.\magenta{β}.2}.2.c.i}: $2\genf{S}_{1}y\genf{D}^*\genf{S}_{1}y\genf{L}\genf{F}\genf{S}\genf{P}\genf{H}\genf{S}\genf{D}_{0}\genf{S}$.

			\item[(ii)] The $p_{1}$-up-door does not collide with the leftmost crossing link, and the pencil collides with the rightmost crossing link. The generating function is

			\casefig{\pwfigs{\pwcasescale}{IB22cii}}\removed{{\bf I.\magenta{β}.2}.2.c.ii}: $2\genf{S}_{1}y\genf{D}^*\genf{S}_{1}y\genf{L}\genf{F}\genf{P}\genf{S}\genf{D}_{0}\genf{S}$.

			\item[(iii)] The $p_{1}$-up-door collides with the leftmost crossing link, and the pencil does not collide with the rightmost crossing link. The generating function is

			\casefig{\pwfigs{\pwcasescale}{IB22ciii}}\removed{{\bf I.\magenta{β}.2}.2.c.iii}: $2\genf{S}_{1}y\genf{D}^*\genf{L}\genf{F}\genf{S}\genf{P}\genf{H}\genf{S}\genf{D}_{0}\genf{S}$.

			\item[(iv)] The $p_{1}$-up-door collides with the leftmost crossing link, and the pencil collides with the rightmost crossing link. The generating function is

			\casefig{\pwfigs{\pwcasescale}{IB22civ}}\removed{{\bf I.\magenta{β}.2}.2.c.iv}: $2\genf{S}_{1}y\genf{D}^*\genf{L}\genf{F}\genf{P}\genf{S}\genf{D}_{0}\genf{S}$.
		\end{itemize}
	\end{itemize}
	
	\item ${\bf B}$ has two pencils. Either both pencils are on the up-path (cases (a) and (b)), or there is some $i\in[2]$ such that ${\bf B}$ has a $p_{i}$-up-pencil and a $p_{3-i}$-down-pencil (case (c)). The two pencils are not both on the down-path: otherwise, by \autoref{obs:doors_at_both_poles} (with up and down exchanged), ${\bf B}$ has no strong up-door. In cases (a) and (b), the two up-doors are counted together by $\genf{D}^2-\genf{D}_{0}^2$: at least one of them is strong, and if neither is, ${\bf B}$ is in I.\magenta{β}.1.3.a. In the figures of (a) and (b), both up-doors are labeled $\genf{D}$; the term $-\genf{D}_{0}^2$ removes the bulbs in which both up-doors are trivial.

	\begin{itemize}
		\item[(a)] The $p_{1}$-up-pencil and the $p_{2}$-up-pencil do not collide.
		
		\begin{itemize}
			\item[(i)] The $p_{1}$-up-pencil does not collide with the leftmost crossing link, and the $p_{2}$-up-pencil does not collide with the rightmost crossing link.  The generating function is
			
			\casefig{\pwfigs{\pwcasescale}{IB23ai}}\removed{{\bf I.\magenta{β}.2}.3.a.i}: $(\genf{D}^2-\genf{D}_{0}^2)\genf{S}_{1}y\genf{S}\genf{P}\genf{H}y\genf{S}_{1}\genf{L}\genf{F}\genf{S}\genf{P}\genf{H}\genf{S}^2$.
			
			\item[(ii)] Either the $p_{1}$-up-pencil collides with the leftmost crossing link and the $p_{2}$-up-pencil does not collide with the rightmost crossing link, or the $p_{1}$-up-pencil does not collide with the leftmost crossing link and the $p_{2}$-up-pencil collides with the rightmost crossing link. The figure shows the first case; the second case gives the same generating function, hence the factor 2. The generating function is
			
			\casefig{\pwfigs{\pwcasescale}{IB23aii}}\removed{{\bf I.\magenta{β}.2}.3.a.ii}: $2(\genf{D}^2-\genf{D}_{0}^2)\genf{S}_{1}y\genf{S}\genf{P}\genf{H}\genf{L}\genf{F}\genf{S}\genf{P}\genf{H}\genf{S}^2$.
			
			\item[(iii)] The $p_{1}$-up-pencil collides with the leftmost crossing link, and the $p_{2}$-up-pencil collides with the rightmost crossing link.  The generating function is
			
			\casefig{\pwfigs{\pwcasescale}{IB23aiii}}\removed{{\bf I.\magenta{β}.2}.3.a.iii}:  $(\genf{D}^2-\genf{D}_{0}^2)\genf{S}_{1}y\genf{S}\genf{P}\genf{H}\genf{L}\genf{F}_{1}\genf{P}\genf{S}^2$.
			
		\end{itemize}
		\item[(b)] The $p_{1}$-up-pencil and the $p_{2}$-up-pencil collide. As in I.\magenta{β}.1.3.a.i, every crossing link ends on $P_{\rm up}$ at the common vertex $q_{\rm last}$ of the two pencils. The generating function is
		
		\casefig{\pwfigs{\pwcasescale}{IB23b}}\removed{{\bf I.\magenta{β}.2}.3.b}: $(\genf{D}^2-\genf{D}_{0}^2)\genf{S}^2\genf{P}\genf{H}\genf{P} \cdot \seq_{\geq 1}(\genf{L}\genf{H}\genf{S})\genf{S}$.

		\item[(c)] There is some $i\in[2]$ such that ${\bf B}$ has a $p_{i}$-up-pencil and a $p_{3-i}$-down-pencil. Then the strong door of the up-path is the $p_{i}$-up-door: a strong $p_{3-i}$-up-door does not collide with the $p_{i}$-up-door, because the $p_{i}$-up-pencil lies between their bases, so it stays at $p_{3-i}$, and \autoref{obs:doors_at_a_pole} excludes this. In the figures we depict the case $i=1$; the case $i=2$ gives the same generating function, hence the factor 2. The cases are those of I.\magenta{β}.1.3.b, with a strong $p_{1}$-up-door.
		\begin{itemize}
			\item[(i)] No crossing link collides with a pencil.  The generating function is

			\casefig{\pwfigs{\pwcasescale}{IB23ci}}\removed{{\bf I.\magenta{β}.2}.3.c.i}: $2\genf{S}_{1}y\genf{D}^*\genf{S}\genf{P}\genf{H}y\genf{S}_{1}\genf{L}\genf{F}\genf{S}\genf{P}\genf{H}\genf{S}\genf{D}_{0}\genf{S}$.

			\item[(ii)] Exactly one pencil collides with a crossing link. This can be either the $p_{1}$-up-pencil or the $p_{2}$-down-pencil, and in the figure we depict the first case; the second case gives the same generating function. Indeed, the generating function of the first case is that of I.\magenta{β}.2.3.c.i without the factor $y\genf{S}_{1}$, which counts the subpath of $P_{\rm up}$ from the vertex $q_{\rm last}$ of the $p_{1}$-up-pencil to the leftmost crossing link, without $q_{\rm last}$; that of the second case is that of I.\magenta{β}.2.3.c.i without the factors $\genf{S}\genf{H}$, which count the subpath of $P_{\rm down}$ from the rightmost crossing link to the vertex $q_{\rm last}$ of the $p_{2}$-down-pencil, without the endpoint of the crossing link; and $\genf{S}\genf{H}=y\genf{S}_{1}$. The generating function is

			\casefig{\pwfigs{\pwcasescale}{IB23cii}}\removed{{\bf I.\magenta{β}.2}.3.c.ii}: $4\genf{S}_{1}y\genf{D}^*\genf{S}\genf{P}\genf{H}\genf{L}\genf{F}\genf{S}\genf{P}\genf{H}\genf{S}\genf{D}_{0}\genf{S}$.

			\item[(iii)] Each pencil collides with a crossing link, and ${\bf B}$ has at least two crossing links. The generating function is

			\casefig{\pwfigs{\pwcasescale}{IB23ciii}}\removed{{\bf I.\magenta{β}.2}.3.c.iii}: $2\genf{S}_{1}y\genf{D}^*\genf{S}\genf{P}\genf{H}\genf{L}\genf{F}^{+}\genf{P}\genf{S}\genf{D}_{0}\genf{S}$.

			\item[(iv)] Each pencil collides with a crossing link, and ${\bf B}$ has only one crossing link. The generating function is

			\casefig{\pwfigs{\pwcasescale}{IB23civ}}\removed{{\bf I.\magenta{β}.2}.3.c.iv}: $2\genf{S}_{1}y\genf{D}^*\genf{S}\genf{P}\genf{H}\genf{L}\genf{P}\genf{S}\genf{D}_{0}\genf{S}$.
		\end{itemize}

	\end{itemize}
\end{enumerate}

\subparagraph{I.\magenta{β}.3.}  Both ${\bf B}$-paths have a strong door. By \autoref{obs:two_paths_doors}(c), there is some $i\in[2]$ such that
${\bf B}$ has a strong $p_{i}$-up-door and a strong $p_{3-i}$-down-door, ${\bf B}$ has no $p_{3-i}$-up-pencil and no $p_{i}$-down-pencil, neither the $p_{3-i}$-up-lateral link nor the $p_{i}$-down-lateral link is of case~(i), and
the implants on the internal vertices of $P_{\rm up}$ other than the $p_{i}$-up-base, and on the internal vertices of $P_{\rm down}$ other than the $p_{3-i}$-down-base, are locks. So the subpath of $P_{\rm up}$ from the $p_{i}$-up-base to $p_{3-i}$ and the subpath of $P_{\rm down}$ from $p_{i}$ to the $p_{3-i}$-down-base, with the implants on their internal vertices, are sequences of locks. By \autoref{obs:two_paths_doors}(b), all doors of ${\bf B}$ are normal.
Exchanging the names of the ${\bf B}$-paths if necessary, we assume that $i=1$, as in the figures.
If both values of $i$ are possible, then ${\bf B}$ has no pencil and the four doors are strong. On each ${\bf B}$-path the two doors collide, as otherwise both would stay at their poles, which \autoref{obs:doors_at_both_poles} excludes. As no lateral link is of case~(i), the internal vertices of the ${\bf B}$-paths other than the two common bases have degree two in $B$, so every crossing link joins the two common bases. Hence ${\bf B}$ has a single crossing link, and ${\bf B}$ is in case 1.(c) below for both values of $i$. So the value of $i$ is unique in all cases except 1.(c).

\begin{itemize}
	\item[1.] ${\bf B}$ has no pencils.
	\begin{itemize}
		\item[(a)] The $p_{1}$-up-door does not collide with the leftmost crossing link, and the $p_{2}$-down-door does not collide with the rightmost crossing link. The generating function is 	
		
		\casefig{\pwfigs{\pwcasescale}{IB31a}}\removed{{\bf I.\magenta{β}.3}.1.a}:  $\genf{S}_{1}y\genf{D}^*\genf{S}_{1}y\genf{L}\genf{F}\genf{S}\genf{D}^*\genf{S}$.
		
		\item[(b)] Exactly one of the two doors collides with a crossing link: the $p_{1}$-up-door with the leftmost crossing link, or the $p_{2}$-down-door with the rightmost crossing link (we draw the first case; hence the factor 2). The generating function is

		\casefig{\pwfigs{\pwcasescale}{IB31b}}\removed{{\bf I.\magenta{β}.3}.1.b}: 	 $2\genf{S}_{1}y\genf{D}^*\genf{L}\genf{F}\genf{S}\genf{D}^*\genf{S}$.
		
		\item[(c)] The $p_{1}$-up-door collides with the leftmost crossing link, and the $p_{2}$-down-door collides with the rightmost crossing link.
		The product below counts a bulb twice if it has the form shown in the figure both for $i=1$ and for $i=2$. Then, as shown above, on each ${\bf B}$-path the two doors collide, ${\bf B}$ has a single crossing link ${\bf L}$, which joins the two common bases, and each ${\bf B}$-path is as in the bulbs that are counted twice in I.\green{α}.3.3, where $q$ is an endpoint of ${\bf L}$. These bulbs have generating function $\frac{1}{2}(y+xy^2)^4\genf{R}_{2}^2\genf{L}$, and the generating function of the case is

		\casefig{\pwfigs{\pwcasescale}{IB31c}}\removed{{\bf I.\magenta{β}.3}.1.c}: $\genf{S}_{1}y\genf{D}^*\genf{L}\genf{F}\genf{S}{(\genf{L}^*(1+y\genf{R}_1)+y\genf{R}_1y+y\genf{R}_1xy^2)}-\frac{1}{2}(y+xy^2)^4\genf{R}_{2}^2\genf{L}$.
		
	\end{itemize}
	
	\item[2.] ${\bf B}$ has exactly one pencil. As ${\bf B}$ has no $p_{2}$-up-pencil and no $p_{1}$-down-pencil, this is the $p_{1}$-up-pencil or the $p_{2}$-down-pencil (hence the factor 2), and the figures show the first case.
	\begin{itemize}
		\item[(a)] The $p_{1}$-up-pencil does not collide with the leftmost crossing link, and the $p_{2}$-down-door does not collide with the rightmost crossing link. The generating function is  	
		
		\casefig{\pwfigs{\pwcasescale}{IB32a}}\removed{{\bf I.\magenta{β}.3}.2.a}: $2\genf{S}_{1}y\genf{D}^*\genf{S}\genf{P}\genf{H}\genf{S}_{1}y\genf{L}\genf{F}\genf{S}\genf{D}^*\genf{S}$.
		
		\item[(b)] The $p_{1}$-up-pencil collides with the leftmost crossing link, and the $p_{2}$-down-door does not collide with the rightmost crossing link. The generating function is
		
		\casefig{\pwfigs{\pwcasescale}{IB32b}}\removed{{\bf I.\magenta{β}.3}.2.b}:
		$2\genf{S}_{1}y\genf{D}^*\genf{S}\genf{P}\genf{H}\genf{L}\genf{F}\genf{S}\genf{D}^*\genf{S}$.
		
		\item[(c)] The $p_{1}$-up-pencil does not collide with the leftmost crossing link, and the $p_{2}$-down-door collides with the rightmost crossing link. The generating function is
		\casefig{\pwfigs{\pwcasescale}{IB32c}}\removed{{\bf I.\magenta{β}.3}.2.c}: $2\genf{S}_1y\genf{D}^*\genf{S}\genf{P}\genf{H}\genf{S}_1y\genf{L}\genf{F}\genf{S}{(\genf{L}^*(1+y\genf{R}_1)+y\genf{R}_1y+y\genf{R}_1xy^2)}$.
		
		\item[(d)] The $p_{1}$-up-pencil collides with the leftmost crossing link, and the $p_{2}$-down-door collides with the rightmost crossing link. The generating function is

		\casefig{\pwfigs{\pwcasescale}{IB32d}}\removed{{\bf I.\magenta{β}.3}.2.d}: 	  $2\genf{S}_{1}y\genf{D}^*\genf{S}\genf{P}\genf{H}\genf{L}\genf{F}\genf{S}{(\genf{L}^*(1+y\genf{R}_1)+y\genf{R}_1y+y\genf{R}_1xy^2)}$.
		
	\end{itemize}
	
	\item[3.] ${\bf B}$ has two pencils. As ${\bf B}$ has no $p_{2}$-up-pencil and no $p_{1}$-down-pencil, the two pencils are the $p_{1}$-up-pencil and the $p_{2}$-down-pencil.
	\begin{itemize}
		\item[(a)] No pencil collides with a crossing link.
		The generating function is
		
		\casefig{\pwfigs{\pwcasescale}{IB33a}}\removed{{\bf I.\magenta{β}.3}.3.a}:  $\genf{S}_{1}y\genf{D}^*\genf{S}\genf{P}\genf{H}  y\genf{S}_{1}\genf{L}\genf{F}\genf{S}\genf{P}\genf{D}^*\genf{S}\genf{S}_{1}y$.
		
		\item[(b)] Either the $p_{1}$-up-pencil collides with the leftmost crossing link and the $p_{2}$-down-pencil does not collide with the rightmost crossing link, or the $p_{1}$-up-pencil does not collide with the leftmost crossing link and the $p_{2}$-down-pencil collides with the rightmost crossing link. The figure shows the first case; the second case gives the same generating function, hence the factor 2. The generating function is   	
		
		\casefig{\pwfigs{\pwcasescale}{IB33b}}\removed{{\bf I.\magenta{β}.3}.3.b}: $2\genf{S}_{1}y\genf{D}^*\genf{S}\genf{P}\genf{H}\genf{L}\genf{F}\genf{S}\genf{P}\genf{D}^*\genf{S}\genf{S}_{1}y$.
		
		\item[(c)] The $p_{1}$-up-pencil collides with the leftmost crossing link, and the $p_{2}$-down-pencil collides with the rightmost crossing link. The generating function is
		
		\casefig{\pwfigs{\pwcasescale}{IB33c}}\removed{{\bf I.\magenta{β}.3}.3.c}: $\genf{S}_{1}y\genf{D}^*\genf{S}\genf{P}\genf{H}\genf{L}\genf{F}\genf{S}\genf{P}\genf{D}^*\genf{S}$.
		
	\end{itemize}
\end{itemize}

\subsection{Case II: 3-bulbs}\label{sec:bulbs_case_II}

By the completeness of the description of the central block (\autoref{sec:central_block}), the internal vertices of the horizontal chords of ${\bf B}$ have degree two in $B$. So the horizontal link of ${\bf B}$ is a link, and every implant of ${\bf B}$ with at least one edge is on an internal vertex of $P_{\rm up}$ or of $P_{\rm down}$. In particular, if both ${\bf B}$-paths have length two, at most two internal vertices of $(p_{1},p_{2})$-paths of $B$ have an implant with at least one edge, namely the internal vertices of $P_{\rm up}$ and $P_{\rm down}$; the second criterion in the choice of the ${\bf B}$-paths puts the vertices with flaps on $P_{\rm up}\cup P_{\rm down}$.
By \autoref{obs:three_bulb_implants}, every implant of ${\bf B}$ is a rooted caterpillar.

\paragraph{Subcase II.\green{α}.} Both ${\bf B}$-paths have length at most two. As shown in \autoref{sec:bulb_classification}, each of them has a single internal vertex.
Let $b_{\rm up}$ and $b_{\rm down}$ be the internal vertices of $P_{\rm up}$ and $P_{\rm down}$.
By case~(ii) of the definition of lateral links, $b_{\rm up}$ is both the $p_{1}$-up-base and the $p_{2}$-up-base, so ${\bf B}$ is up-collisional; in the same way, ${\bf B}$ is down-collisional.
Because





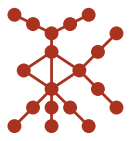
\[\{\obspwpw{12-4-1},\obspwpw{20-2-1},\obspwpw{15-3-2},\obspwpw{16-3-1},\obspwpw{18-2-1},\obspwpw{19-2-1}\}\subseteq{\bf obs}({\cal G}),\]
the implants on $b_{\rm up}$ and $b_{\rm down}$ are rooted caterpillars.
An implant with at least one edge is counted by $\genf{R}_{1}$. Let $X$ be the set of the vertices in $\{b_{\rm up},b_{\rm down}\}$
that have degree more than two in $B$.

There are six cases, shown in the next figure. In this figure and in the figure of $\mathbf{Q}_{2}$ in Subcase II.\magenta{β}, the light-gray region is the set of $(p_{1},p_{2})$-paths of length two whose middle vertex has degree two in $B$, and the number next to the brace is the lower bound on the size of this set; the edges drawn on both sides of an implant are the factors $y$ of $y\genf{R}_{1}y$.

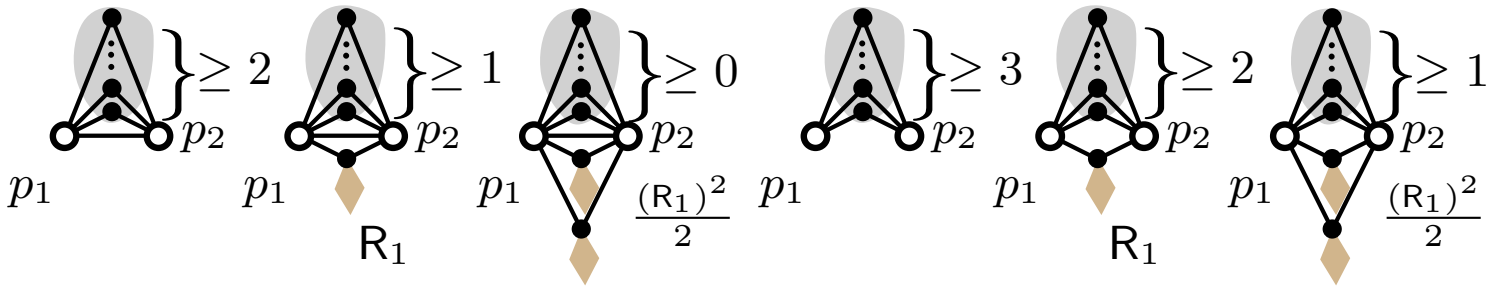
\begin{center}
	{\tikzset{ipel/.append style={font=\small}}\pwfigs{\pwcasescale}{IIA}}\\ \removed{Subcase: {\bf II.\green{α}}}
\end{center}		

\begin{enumerate}
	\item   $|X|=0$ and $p_{1}p_{2}\in E(B)$. Then the generating function is $y \cdot \mathsf{set}_{\geq 2}(xy^2)=y(e^{xy^2}-xy^2-1)$.
	\item  $|X|=1$ and $p_{1}p_{2}\in E(B)$. Then the generating function is $y \cdot \mathsf{set}_{\geq 1}(xy^2)y\genf{R}_{1}y=y(e^{xy^2}-1)y\genf{R}_{1}y$.
	\item $|X|=2$ and $p_{1}p_{2}\in E(B)$. Then the generating function is $y \cdot \mathsf{set}_{\geq 0}(xy^2)\frac{(y\genf{R}_{1}y)^{2}}{2}=ye^{xy^2}\frac{(y\genf{R}_{1}y)^{2}}{2}$.
	\item   $|X|=0$ and $p_{1}p_{2}\notin E(B)$. Then the generating function is $\mathsf{set}_{\geq 3}(xy^2)=e^{xy^2}-\frac{(xy^2)^2}{2}-xy^2-1$.
	\item  $|X|=1$ and $p_{1}p_{2}\notin E(B)$. Then the generating function is $\mathsf{set}_{\geq 2}(xy^2)y\genf{R}_{1}y=(e^{xy^2}-xy^2-1)y\genf{R}_{1}y$.
	\item $|X|=2$ and $p_{1}p_{2}\notin E(B)$. Then the generating function is $\mathsf{set}_{\geq 1}(xy^2)\frac{(y\genf{R}_{1}y)^{2}}{2}=(e^{xy^2}-1)\frac{(y\genf{R}_{1}y)^{2}}{2}$.
\end{enumerate}

\paragraph{Subcase II.\magenta{β}.} Exactly one of the ${\bf B}$-paths (called the \emph{long path}) has length at least 3. Exchanging the names of the ${\bf B}$-paths if necessary, we may assume that the long path is $P_{\rm up}$; the doors and pencils considered below are those of $P_{\rm up}$.
The down-path $P_{\rm down}$ has length two: it is not the long path, so it has length at most two, and, if it were the edge $p_{1}p_{2}$, a horizontal chord (\autoref{obs:three_bulb_horizontal_chord}), which is not this edge, would be a $(p_{1},p_{2})$-path of length two internally vertex-disjoint from $P_{\rm up}$, contrary to the maximality of $|P_{\rm up}|+|P_{\rm down}|$.
Let ${\bf Q}_{2}=(Q_{2},p_{1},p_{2})$, where $Q_{2}$ is the union of $P_{\rm down}$, of the implant on its internal vertex, and of the horizontal link of ${\bf B}$.
Then ${\bf Q}_{2}$ is one of the 2-graphs
in the following figure (drawn as in Subcase II.\green{α}).
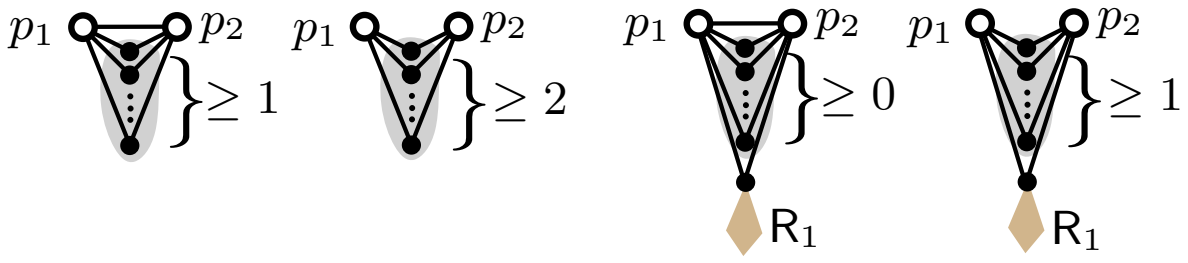
\bigskip

\casefig{\pwfigs{\pwcasescale}{myW}}\medskip

We denote ${\bf Q}_{2}$ by \raisebox{-1.6mm}{\pwfigh{.5cm}{myWpic}}.
Only the internal vertex of $P_{\rm down}$ can have an implant with at least one edge in $Q_{2}$ (see the beginning of Case~II), and, because $\{\obspwpw{17-2-7},\obspwpw{15-3-4},\obspwpw{12-4-1}\}\subseteq{\bf obs}({\cal G})$, this implant is a rooted caterpillar. The generating function of ${\bf Q}_{2}$ is
\[\genf{Q}_{2}=
y \cdot \mathsf{set}_{\geq 1}(xy^2)+
\mathsf{set}_{\geq 2}(xy^2)+
y\genf{R}_{1}y^2 \cdot \mathsf{set}_{\geq 0}(xy^2)+
\genf{R}_{1}y^2\mathsf{set}_{\geq 1}(xy^2).\]

Suppose that both up-doors are strong. By \autoref{obs:doors_at_both_poles} (see the obstructions $\obspwpw{6-4-1}$, $\obspwpw{8-3-1}$, $\obspwpw{12-4-1}$), at least one of them does not stay at its pole. So the two up-doors collide, and at most one of their lateral links is of case~(i).
We call this the \emph{special case}. In the special case, the lateral link at each pole is an edge, is a single path of length two whose middle vertex has degree two in $B$, or is of case~(i). The two lateral links are not both edges (because $P_{\rm up}$ has length at least three) and not both of case~(i), and all the other combinations occur.
For example, $P_{\rm up}=p_{1}aqbp_{2}$, where $a$ and $b$ have degree two in $B$ and the implant on $q$ is a path of length two that starts at $q$.
The special case is counted in II.\magenta{β}.1.2.

By \autoref{obs:doors_at_both_poles}, there is at most one up-pencil.
If there is a $p_{i}$-up-pencil, then the $p_{3-i}$-up-door is not strong: it does not collide with the $p_{i}$-up-door, because the pencil lies between their bases, so a strong $p_{3-i}$-up-door would stay at $p_{3-i}$, which \autoref{obs:doors_at_both_poles} excludes.

We distinguish the following cases.

\subparagraph{II.\magenta{β}.1.} There is no up-pencil in ${\bf B}$.

\begin{enumerate}
	\item None of the up-doors is strong. Then ${\bf B}$ has no up-chord: an up-chord is in an up-link, which is in a pencil, or in a lateral link of case~(i), which gives a strong door. The implants on the internal vertices of $P_{\rm up}$ are locks: on a vertex that is not a base, by \autoref{obs:implant_lock}, and on a base, because an implant that is not a lock gives a strong door. So $P_{\rm up}$ is a 2-sequence of locks between two edges:
	
	\casefig{\pwfigs{\pwcasescale}{IIB11}}\removed{{\bf II.\magenta{β}.1}.1}:  $\genf{Q}_{2}y\genf{S}_{2}y$.
	
	\item At least one up-door is strong. For $i\in[2]$, the term $\genf{D}^{*}_{1}\genf{S}\genf{H}y+\genf{D}^{*}_{2}\genf{S}$ counts the up-paths that have a strong $p_{i}$-up-door, read from $p_{i}$, followed by a sequence of locks up to $p_{3-i}$; after a strong 1-door this sequence has at least one lock, because $P_{\rm up}$ has length at least three. The factor $2$ is for the two values of $i$; the figure shows $i=1$, with a strong 1-door and with a strong 2-door.
	Every up-path of this case is counted for at least one value of $i$. If only the $p_{i}$-up-door is strong, the rest of $P_{\rm up}$ after it is a sequence of locks. In the special case, if a lateral link is of case~(i), then $P_{\rm up}$, read from the pole of this lateral link, is the door with this lateral link followed by a sequence of locks; read from the other pole, $P_{\rm up}$ is not a strong door followed by a sequence of locks.
	An up-path is counted for both values of $i$ exactly when it is in the special case and no lateral link is of case~(i). Then each lateral link is an edge or a single path of length two whose middle vertex has degree two in $B$, the two lateral links are not both edges, and the implant on the common base is a rooted 2-caterpillar, because the doors are strong. These up-paths have generating function $\big((y+xy^{2})^{2}-y^{2}\big)\genf{R}_{2}=(2xy^{3}+x^{2}y^{4})\genf{R}_{2}$, and we subtract this generating function once. The generating function is
	
	\casefig{\pwfigs{\pwcasescale}{IIB12}}\removed{{\bf II.\magenta{β}.1}.2}: $\big(2(\genf{D}^{*}_{1}\genf{S}\genf{H}y+ \genf{D}^{*}_{2}\genf{S})-(2xy^{3}+x^{2}y^{4})\genf{R}_{2}\big)\genf{Q}_{2}$.
	
\end{enumerate}

\subparagraph{II.\magenta{β}.2.} There is an up-pencil in ${\bf B}$. It is the $p_{i}$-up-pencil for some $i\in[2]$; the factor $2$ is for the two values of $i$, and the figure shows $i=1$. As shown above, the $p_{3-i}$-up-door is not strong; see also the obstructions


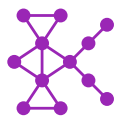
\[\{\obspwpw{6-4-1},\obspwpw{8-3-1},\obspwpw{12-4-1}\}\subseteq {\bf obs}({\cal G}).\]
So the $p_{3-i}$-up-door, if it exists, is trivial, and it is counted as part of a sequence of locks. Therefore, the generating function is

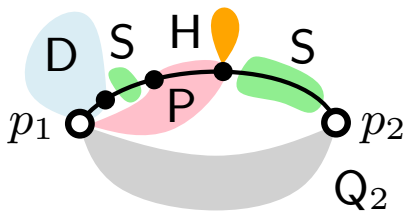
\casefig{\pwfigs{\pwcasescale}{IIB2}}\removed{{\bf II.\magenta{β}.2}}: $2\genf{Q}_{2}\genf{D}\genf{S}\genf{P}\genf{H}\genf{S}$.

\paragraph{Subcase II.\blue{γ}.} Both ${\bf B}$-paths $P_{\rm up}$ and $P_{\rm down}$ have length at least 3.
As shown at the beginning of Case~II, the internal vertices of the horizontal chords have degree two in $B$ (see also the obstruction $\obspwpw{8-2-2}$), so the horizontal link of ${\bf B}$ is a link, with generating function $\genf{L}$.

We distinguish the following cases.

\subparagraph{II.\blue{γ}.1.} There is no up-pencil and no down-pencil in ${\bf B}$.

\begin{enumerate}
	\item  ${\bf B}$ has no strong door. Then each ${\bf B}$-path is a 2-sequence of locks between two edges, and the factor $\frac{1}{2}$ is for the up/down symmetry:
	
	\casefig{\pwfigs{\pwcasescale}{IIC11}}\removed{{\bf II.\blue{γ}.1}.1}: ${\frac{1}{2}}\genf{L}(\genf{S}_2y^2)^{2}$.
	
	\item Exactly one ${\bf B}$-path of ${\bf B}$ has a strong door. We choose the names of the ${\bf B}$-paths so that this ${\bf B}$-path is the up-path. The up-path can be in the special case of Subcase II.\magenta{β}. As in II.\magenta{β}.1.2, the up-path is counted by $2(\genf{D}^*_{1}\genf{S}\genf{H}y+\genf{D}^*_{2}\genf{S})-(2xy^{3}+x^{2}y^{4})\genf{R}_{2}$; the figure shows a strong $p_{1}$-up-door. The down-path has no pencil and no strong door, so it is a 2-sequence of locks between two edges.

	\casefig{\pwfigs{\pwcasescale}{IIC12}}\removed{{\bf II.\blue{γ}.1}.2}: $\genf{S}_2y^2\genf{L}\big(2(\genf{D}^*_{1}\genf{S}\genf{H}y+\genf{D}^*_{2}\genf{S})-(2xy^{3}+x^{2}y^{4})\genf{R}_{2}\big)$.

	\item Both ${\bf B}$-paths of ${\bf B}$ have a strong door.
	By \autoref{obs:doors_at_a_pole}, for each $i\in[2]$, the $p_{i}$-up-door and the $p_{i}$-down-door are not both strong doors that stay at $p_{i}$; see the obstructions
	\[\left\{\obspwpw{11-2-1},\obspwpw{11-2-2},\obspwpw{15-1-1},\obspwpw{15-1-2},\obspwpw{15-1-3},\obspwpw{8-3-1}\right\}\subseteq{\bf obs}({\cal G}).\]
	They can both be strong when one of them does not stay at $p_{i}$, that is, in the special case.
	Recall that a strong door that does not stay at its pole collides with the door at the other pole and is strong only because the implant on their common base is not a lock; so the door at the other pole is strong too.
	As in II.\magenta{β}.1.2, a ${\bf B}$-path with a strong door is counted by $\genf{D}^*_1\genf{S}\genf{H}y+\genf{D}^*_2\genf{S}$ read from $p_{1}$, or read from $p_{2}$, or both.
	If it is counted only when read from $p_{1}$, it has a strong door that stays at $p_{1}$: either it has only one strong door, which then stays at its pole $p_{1}$, or it is in the special case and its lateral link at $p_{1}$ is of case~(i).
	So the two ${\bf B}$-paths are not both counted only when read from $p_{1}$, and in the same way not both only when read from $p_{2}$.
	Hence we can choose the names of the ${\bf B}$-paths so that the up-path is counted when read from $p_{1}$ and the down-path when read from $p_{2}$; the figure shows the case where the $p_{1}$-up-door and the $p_{2}$-down-door are strong. Its third picture stands for two configurations: one of these two doors is a 1-door and the other one is a 2-door; this gives the factor 2 in the generating function.
	This choice is unique, except when both ${\bf B}$-paths are counted from both poles, that is, both are in the special case without a lateral link of case~(i). These bulbs are counted twice by $\genf{L}(\genf{D}^*_1\genf{S}\genf{H}y+\genf{D}^*_2\genf{S})^2$, the first term of the generating function below, and once by $\frac{1}{2}\genf{L}(2xy^{3}+x^{2}y^{4})^{2}\genf{R}_{2}^{2}$.
	The generating function is
	
	\casefig{\pwfigs{\pwcasescale}{IIC14}}\removed{{\bf II.\blue{γ}.1}.3}: $\genf{L}((\genf{D}^*_1\genf{S}\genf{H}y)^2+(\genf{D}^*_2\genf{S})^2+2(\genf{D}^*_1\genf{S}\genf{H}y)(\genf{D}^*_2\genf{S})
	)-\frac{1}{2}\genf{L}(2xy^{3}+x^{2}y^{4})^{2}\genf{R}_{2}^{2}$.

\end{enumerate} 

\subparagraph{II.\blue{γ}.2.}  ${\bf B}$ has exactly one pencil. It can be a $p_{i}$-up-pencil or a $p_{i}$-down-pencil, for some $i\in[2]$. Exchanging the names of the ${\bf B}$-paths if necessary, we may assume that it is an up-pencil. We describe the case of the $p_{1}$-up-pencil, shown in the figure; the case of the $p_{2}$-up-pencil is symmetric and gives the same generating function, hence the factor 2. As ${\bf B}$ has an up-pencil, the up-path has length at least 3.
{As ${\bf B}$ has exactly one pencil, $P_{\rm down}$ has no pencil, and, by \autoref{obs:doors_at_a_pole}, the $p_{1}$-down-door is not a strong door that stays at $p_{1}$. Except in the configuration of length three described below, the $p_{2}$-down-door exists. Indeed, suppose that it does not exist. Then, by the definition of doors, the $p_{2}$-down-lateral link is the edge from $p_{2}$ to its neighbor $x$ in $P_{\rm down}$, given by case~(ii) of its definition, and the implant on $x$ has no edge. As $P_{\rm down}$ has length at least three, and outside this configuration, $x$ then has degree at least three in $B$, so it is an endpoint of a chord. In Case~II there is no crossing chord, a horizontal chord joins the poles, and a $p_{2}$-down-chord does not end at a neighbor of $p_{2}$ in $P_{\rm down}$, so this chord is a $p_{1}$-down-chord. It is in a $p_{1}$-down-pencil or in a $p_{1}$-down-lateral link of case~(i), which gives a strong $p_{1}$-down-door that stays at $p_{1}$; both are excluded. The implant on every internal vertex of $P_{\rm down}$ other than the $p_{2}$-down-base is a lock: on a vertex that is not a base, by \autoref{obs:implant_lock}, and on the $p_{1}$-down-base, because otherwise the $p_{1}$-down-door is strong and does not collide with the $p_{2}$-down-door, so it stays at $p_{1}$, which is excluded. So, read from $p_{2}$, $P_{\rm down}$ is the $p_{2}$-down-door followed by a sequence of locks, with at least one lock after a 1-door. The generating function corresponding to $P_{\rm down}$
	is $\genf{D}_{1}y\genf{S}_{1}y+\genf{D}_{2}\genf{S}$, where $\genf{D}_{1}$ and $\genf{D}_{2}$ count the $p_{2}$-down-door. A down-path of length three whose two internal vertices have degree two in $B$ has no $p_{2}$-down-door (case~(ii) of the definition of lateral links); it is counted once by $\genf{D}_{2}\genf{S}$, with a single path of length two in $\genf{L}_{2}$ and a single vertex in $\genf{R}$. As in II.\magenta{β}.2, the $p_{2}$-up-door is not strong, so the generating function corresponding to $P_{\rm up}$ is $\genf{D}\genf{S}\genf{P}\genf{H}\genf{S}$. }
The  generating function is

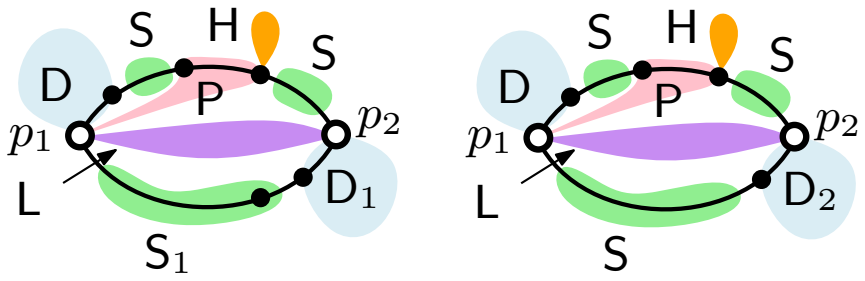
\casefig{\pwfigs{\pwcasescale}{IIC2}}\removed{{\bf II.\blue{γ}.2}}: $2\genf{L}(\genf{D}_{1}y\genf{S}_{1}y+\genf{D}_{2}\genf{S})\genf{D}\genf{S}\genf{P}\genf{H}\genf{S}$.

\subparagraph{II.\blue{γ}.3.} ${\bf B}$ has two pencils. By \autoref{obs:doors_at_a_pole} and \autoref{obs:doors_at_both_poles}, they are a $p_{i}$-up-pencil and a $p_{3-i}$-down-pencil for some $i\in[2]$, and we choose the names of the ${\bf B}$-paths so that $i=1$. As shown in Subcase II.\magenta{β}, the $p_{2}$-up-door is not strong; in the same way, because of the $p_{2}$-down-pencil, the $p_{1}$-down-door is not strong. As for the up-path in the previous case, each ${\bf B}$-path is counted by
$\genf{D}\genf{S}\genf{P}\genf{H}\genf{S}$, read from the pole of its pencil. The  generating function is

\casefig{\pwfigs{\pwcasescale}{IIC3}}\removed{{\bf II.\blue{γ}.3}}: $\genf{L}(\genf{D}\genf{S}\genf{P}\genf{H}\genf{S})^2$.
\medskip

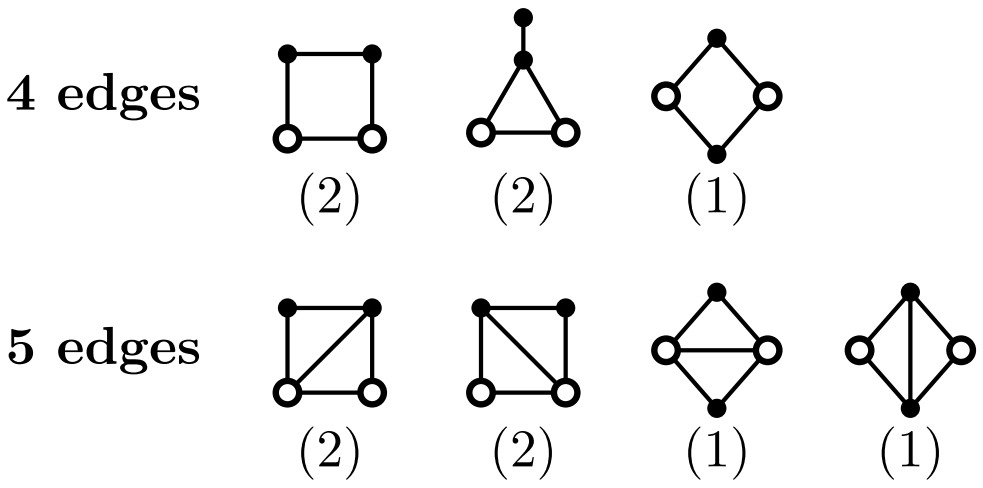
\begin{figure}[htbp]
\begin{center}
\begin{tikzpicture}[thick,scale=0.8,
  bulbb/.style={pwv},bulbw/.style={pwpole}]
\node[anchor=east,font=\bfseries] at (-0.9,0) {4 edges};
\begin{scope}[shift={(0,0)}]
\draw (-0.35,-0.35)--(-0.35,0.35) (-0.35,0.35)--(0.35,0.35) (0.35,0.35)--(0.35,-0.35) (0.35,-0.35)--(-0.35,-0.35);
\node[bulbw] at (-0.35,-0.35) {};
\node[bulbw] at (0.35,-0.35) {};
\node[bulbb] at (-0.35,0.35) {};
\node[bulbb] at (0.35,0.35) {};
\node at (0,-0.85) {(2)};
\end{scope}
\begin{scope}[shift={(1.6,0)}]
\draw (-0.35,-0.3)--(0,0.3) (0,0.3)--(0.35,-0.3) (0.35,-0.3)--(-0.35,-0.3) (0,0.3)--(0,0.65);
\node[bulbw] at (-0.35,-0.3) {};
\node[bulbw] at (0.35,-0.3) {};
\node[bulbb] at (0,0.3) {};
\node[bulbb] at (0,0.65) {};
\node at (0,-0.85) {(2)};
\end{scope}
\begin{scope}[shift={(3.2,0)}]
\draw (-0.42,0)--(0,0.48) (0,0.48)--(0.42,0) (0.42,0)--(0,-0.48) (0,-0.48)--(-0.42,0);
\node[bulbw] at (-0.42,0) {};
\node[bulbw] at (0.42,0) {};
\node[bulbb] at (0,0.48) {};
\node[bulbb] at (0,-0.48) {};
\node at (0,-0.85) {(1)};
\end{scope}
\node[anchor=east,font=\bfseries] at (-0.9,-2.1) {5 edges};
\begin{scope}[shift={(0,-2.1)}]
\draw (-0.35,-0.35)--(-0.35,0.35) (-0.35,0.35)--(0.35,0.35) (0.35,0.35)--(0.35,-0.35) (0.35,-0.35)--(-0.35,-0.35) (-0.35,-0.35)--(0.35,0.35);
\node[bulbw] at (-0.35,-0.35) {};
\node[bulbw] at (0.35,-0.35) {};
\node[bulbb] at (-0.35,0.35) {};
\node[bulbb] at (0.35,0.35) {};
\node at (0,-0.85) {(2)};
\end{scope}
\begin{scope}[shift={(1.6,-2.1)}]
\draw (-0.35,-0.35)--(-0.35,0.35) (-0.35,0.35)--(0.35,0.35) (0.35,0.35)--(0.35,-0.35) (0.35,-0.35)--(-0.35,-0.35) (-0.35,0.35)--(0.35,-0.35);
\node[bulbw] at (-0.35,-0.35) {};
\node[bulbw] at (0.35,-0.35) {};
\node[bulbb] at (-0.35,0.35) {};
\node[bulbb] at (0.35,0.35) {};
\node at (0,-0.85) {(2)};
\end{scope}
\begin{scope}[shift={(3.2,-2.1)}]
\draw (-0.42,0)--(0,0.48) (0,0.48)--(0.42,0) (0.42,0)--(0,-0.48) (0,-0.48)--(-0.42,0) (-0.42,0)--(0.42,0);
\node[bulbw] at (-0.42,0) {};
\node[bulbw] at (0.42,0) {};
\node[bulbb] at (0,0.48) {};
\node[bulbb] at (0,-0.48) {};
\node at (0,-0.85) {(1)};
\end{scope}
\begin{scope}[shift={(4.8,-2.1)}]
\draw (-0.42,0)--(0,0.48) (0,0.48)--(0.42,0) (0.42,0)--(0,-0.48) (0,-0.48)--(-0.42,0) (0,0.48)--(0,-0.48);
\node[bulbw] at (-0.42,0) {};
\node[bulbw] at (0.42,0) {};
\node[bulbb] at (0,0.48) {};
\node[bulbb] at (0,-0.48) {};
\node at (0,-0.85) {(1)};
\end{scope}
\end{tikzpicture}
\end{center}
\caption{The bulbs with two non-pole vertices, with 4 edges (first row) and 5 edges (second row). The poles are white and the non-pole vertices are black; the number below a bulb is the number of its labelings. There are 5 labeled bulbs with 4 edges and 6 with 5 edges, which gives the term $(6y^5+5y^4)\frac{x^2}{2!}$ of $\mathsf{B}(x,y)$. Up to isomorphism, there are 3 bulbs with 4 edges and 4 with 5 edges, which gives the term $(4y^5+3y^4)x^2$ of $\mathsf{B}_{u}(x,y)$.}
\label{fig:bulbs_two_vertices}
\end{figure}

\begin{figure}[htbp]
\begin{center}
\begin{tikzpicture}[thick,scale=0.8,
  bulbb/.style={pwv},bulbw/.style={pwpole}]
\node[anchor=east,font=\bfseries] at (-0.9,0) {5 edges};
\begin{scope}[shift={(0,0)}]
\draw (-0.3,-0.4)--(-0.48,0.15) (-0.48,0.15)--(0,0.5) (0,0.5)--(0.48,0.15) (0.48,0.15)--(0.3,-0.4) (0.3,-0.4)--(-0.3,-0.4);
\node[bulbw] at (-0.3,-0.4) {};
\node[bulbw] at (0.3,-0.4) {};
\node[bulbb] at (-0.48,0.15) {};
\node[bulbb] at (0,0.5) {};
\node[bulbb] at (0.48,0.15) {};
\node at (0,-0.85) {(6)};
\end{scope}
\begin{scope}[shift={(1.6,0)}]
\draw (-0.35,-0.35)--(-0.35,0.35) (-0.35,0.35)--(0.35,0.35) (0.35,0.35)--(0.35,-0.35) (0.35,-0.35)--(-0.35,-0.35) (-0.35,0.35)--(-0.6,0.62);
\node[bulbw] at (-0.35,-0.35) {};
\node[bulbw] at (0.35,-0.35) {};
\node[bulbb] at (-0.35,0.35) {};
\node[bulbb] at (0.35,0.35) {};
\node[bulbb] at (-0.6,0.62) {};
\node at (0,-0.85) {(6)};
\end{scope}
\begin{scope}[shift={(3.2,0)}]
\draw (-0.35,-0.35)--(-0.35,0.35) (-0.35,0.35)--(0.35,0.35) (0.35,0.35)--(0.35,-0.35) (0.35,-0.35)--(-0.35,-0.35) (0.35,0.35)--(0.6,0.62);
\node[bulbw] at (-0.35,-0.35) {};
\node[bulbw] at (0.35,-0.35) {};
\node[bulbb] at (-0.35,0.35) {};
\node[bulbb] at (0.35,0.35) {};
\node[bulbb] at (0.6,0.62) {};
\node at (0,-0.85) {(6)};
\end{scope}
\begin{scope}[shift={(4.8,0)}]
\draw (-0.48,0)--(-0.3,0.48) (-0.3,0.48)--(0.3,0.48) (0.3,0.48)--(0.48,0) (0.48,0)--(0,-0.45) (0,-0.45)--(-0.48,0);
\node[bulbw] at (-0.48,0) {};
\node[bulbb] at (-0.3,0.48) {};
\node[bulbb] at (0.3,0.48) {};
\node[bulbw] at (0.48,0) {};
\node[bulbb] at (0,-0.45) {};
\node at (0,-0.85) {(6)};
\end{scope}
\begin{scope}[shift={(6.4,0)}]
\draw (-0.42,0)--(0,0.48) (0,0.48)--(0.42,0) (0.42,0)--(0,-0.48) (0,-0.48)--(-0.42,0) (0,0.48)--(0,0.85);
\node[bulbw] at (-0.42,0) {};
\node[bulbw] at (0.42,0) {};
\node[bulbb] at (0,0.48) {};
\node[bulbb] at (0,-0.48) {};
\node[bulbb] at (0,0.85) {};
\node at (0,-0.85) {(6)};
\end{scope}
\begin{scope}[shift={(8,0)}]
\draw (-0.35,-0.3)--(0,0.3) (0,0.3)--(0.35,-0.3) (0.35,-0.3)--(-0.35,-0.3) (0,0.3)--(0,0.62) (0,0.62)--(0,0.94);
\node[bulbw] at (-0.35,-0.3) {};
\node[bulbw] at (0.35,-0.3) {};
\node[bulbb] at (0,0.3) {};
\node[bulbb] at (0,0.62) {};
\node[bulbb] at (0,0.94) {};
\node at (0,-0.85) {(6)};
\end{scope}
\begin{scope}[shift={(9.6,0)}]
\draw (-0.35,-0.3)--(0,0.3) (0,0.3)--(0.35,-0.3) (0.35,-0.3)--(-0.35,-0.3) (0,0.3)--(-0.28,0.62) (0,0.3)--(0.28,0.62);
\node[bulbw] at (-0.35,-0.3) {};
\node[bulbw] at (0.35,-0.3) {};
\node[bulbb] at (0,0.3) {};
\node[bulbb] at (-0.28,0.62) {};
\node[bulbb] at (0.28,0.62) {};
\node at (0,-0.85) {(3)};
\end{scope}
\node[anchor=east,font=\bfseries] at (-0.9,-2.1) {6 edges};
\begin{scope}[shift={(0,-2.1)}]
\draw (-0.3,-0.4)--(-0.48,0.15) (-0.48,0.15)--(0,0.5) (0,0.5)--(0.48,0.15) (0.48,0.15)--(0.3,-0.4) (0.3,-0.4)--(-0.3,-0.4) (-0.3,-0.4)--(0.48,0.15);
\node[bulbw] at (-0.3,-0.4) {};
\node[bulbw] at (0.3,-0.4) {};
\node[bulbb] at (-0.48,0.15) {};
\node[bulbb] at (0,0.5) {};
\node[bulbb] at (0.48,0.15) {};
\node at (0,-0.85) {(6)};
\end{scope}
\begin{scope}[shift={(1.6,-2.1)}]
\draw (-0.3,-0.4)--(-0.48,0.15) (-0.48,0.15)--(0,0.5) (0,0.5)--(0.48,0.15) (0.48,0.15)--(0.3,-0.4) (0.3,-0.4)--(-0.3,-0.4) (0.3,-0.4)--(-0.48,0.15);
\node[bulbw] at (-0.3,-0.4) {};
\node[bulbw] at (0.3,-0.4) {};
\node[bulbb] at (-0.48,0.15) {};
\node[bulbb] at (0,0.5) {};
\node[bulbb] at (0.48,0.15) {};
\node at (0,-0.85) {(6)};
\end{scope}
\begin{scope}[shift={(3.2,-2.1)}]
\draw (-0.3,-0.4)--(-0.48,0.15) (-0.48,0.15)--(0,0.5) (0,0.5)--(0.48,0.15) (0.48,0.15)--(0.3,-0.4) (0.3,-0.4)--(-0.3,-0.4) (-0.3,-0.4)--(0,0.5);
\node[bulbw] at (-0.3,-0.4) {};
\node[bulbw] at (0.3,-0.4) {};
\node[bulbb] at (-0.48,0.15) {};
\node[bulbb] at (0,0.5) {};
\node[bulbb] at (0.48,0.15) {};
\node at (0,-0.85) {(6)};
\end{scope}
\begin{scope}[shift={(4.8,-2.1)}]
\draw (-0.3,-0.4)--(-0.48,0.15) (-0.48,0.15)--(0,0.5) (0,0.5)--(0.48,0.15) (0.48,0.15)--(0.3,-0.4) (0.3,-0.4)--(-0.3,-0.4) (0.3,-0.4)--(0,0.5);
\node[bulbw] at (-0.3,-0.4) {};
\node[bulbw] at (0.3,-0.4) {};
\node[bulbb] at (-0.48,0.15) {};
\node[bulbb] at (0,0.5) {};
\node[bulbb] at (0.48,0.15) {};
\node at (0,-0.85) {(6)};
\end{scope}
\begin{scope}[shift={(6.4,-2.1)}]
\draw (-0.48,0)--(-0.3,0.48) (-0.3,0.48)--(0.3,0.48) (0.3,0.48)--(0.48,0) (0.48,0)--(0,-0.45) (0,-0.45)--(-0.48,0) (-0.48,0)--(0.3,0.48);
\node[bulbw] at (-0.48,0) {};
\node[bulbb] at (-0.3,0.48) {};
\node[bulbb] at (0.3,0.48) {};
\node[bulbw] at (0.48,0) {};
\node[bulbb] at (0,-0.45) {};
\node at (0,-0.85) {(6)};
\end{scope}
\begin{scope}[shift={(8,-2.1)}]
\draw (-0.48,0)--(-0.3,0.48) (-0.3,0.48)--(0.3,0.48) (0.3,0.48)--(0.48,0) (0.48,0)--(0,-0.45) (0,-0.45)--(-0.48,0) (-0.3,0.48)--(0.48,0);
\node[bulbw] at (-0.48,0) {};
\node[bulbb] at (-0.3,0.48) {};
\node[bulbb] at (0.3,0.48) {};
\node[bulbw] at (0.48,0) {};
\node[bulbb] at (0,-0.45) {};
\node at (0,-0.85) {(6)};
\end{scope}
\begin{scope}[shift={(9.6,-2.1)}]
\draw (-0.48,0)--(-0.3,0.48) (-0.3,0.48)--(0.3,0.48) (0.3,0.48)--(0.48,0) (0.48,0)--(0,-0.45) (0,-0.45)--(-0.48,0) (-0.48,0)--(0.48,0);
\node[bulbw] at (-0.48,0) {};
\node[bulbb] at (-0.3,0.48) {};
\node[bulbb] at (0.3,0.48) {};
\node[bulbw] at (0.48,0) {};
\node[bulbb] at (0,-0.45) {};
\node at (0,-0.85) {(6)};
\end{scope}
\begin{scope}[shift={(11.2,-2.1)}]
\draw (-0.48,0)--(-0.3,0.48) (-0.3,0.48)--(0.3,0.48) (0.3,0.48)--(0.48,0) (0.48,0)--(0,-0.45) (0,-0.45)--(-0.48,0) (-0.3,0.48)--(0,-0.45);
\node[bulbw] at (-0.48,0) {};
\node[bulbb] at (-0.3,0.48) {};
\node[bulbb] at (0.3,0.48) {};
\node[bulbw] at (0.48,0) {};
\node[bulbb] at (0,-0.45) {};
\node at (0,-0.85) {(6)};
\end{scope}
\begin{scope}[shift={(12.8,-2.1)}]
\draw (-0.48,0)--(-0.3,0.48) (-0.3,0.48)--(0.3,0.48) (0.3,0.48)--(0.48,0) (0.48,0)--(0,-0.45) (0,-0.45)--(-0.48,0) (0.3,0.48)--(0,-0.45);
\node[bulbw] at (-0.48,0) {};
\node[bulbb] at (-0.3,0.48) {};
\node[bulbb] at (0.3,0.48) {};
\node[bulbw] at (0.48,0) {};
\node[bulbb] at (0,-0.45) {};
\node at (0,-0.85) {(6)};
\end{scope}
\begin{scope}[shift={(0,-4.2)}]
\draw (-0.35,-0.35)--(-0.35,0.35) (-0.35,0.35)--(0.35,0.35) (0.35,0.35)--(0.35,-0.35) (0.35,-0.35)--(-0.35,-0.35) (-0.35,-0.35)--(-0.08,0.1) (-0.08,0.1)--(0.35,0.35);
\node[bulbw] at (-0.35,-0.35) {};
\node[bulbw] at (0.35,-0.35) {};
\node[bulbb] at (-0.35,0.35) {};
\node[bulbb] at (0.35,0.35) {};
\node[bulbb] at (-0.08,0.1) {};
\node at (0,-0.85) {(3)};
\end{scope}
\begin{scope}[shift={(1.6,-4.2)}]
\draw (-0.35,-0.35)--(-0.35,0.35) (-0.35,0.35)--(0.35,0.35) (0.35,0.35)--(0.35,-0.35) (0.35,-0.35)--(-0.35,-0.35) (-0.35,0.35)--(0.08,0.1) (0.08,0.1)--(0.35,-0.35);
\node[bulbw] at (-0.35,-0.35) {};
\node[bulbw] at (0.35,-0.35) {};
\node[bulbb] at (-0.35,0.35) {};
\node[bulbb] at (0.35,0.35) {};
\node[bulbb] at (0.08,0.1) {};
\node at (0,-0.85) {(3)};
\end{scope}
\begin{scope}[shift={(3.2,-4.2)}]
\draw (-0.35,-0.35)--(-0.35,0.35) (-0.35,0.35)--(0.35,0.35) (0.35,0.35)--(0.35,-0.35) (0.35,-0.35)--(-0.35,-0.35) (-0.35,0.35)--(-0.6,0.62) (-0.35,-0.35)--(0.35,0.35);
\node[bulbw] at (-0.35,-0.35) {};
\node[bulbw] at (0.35,-0.35) {};
\node[bulbb] at (-0.35,0.35) {};
\node[bulbb] at (0.35,0.35) {};
\node[bulbb] at (-0.6,0.62) {};
\node at (0,-0.85) {(6)};
\end{scope}
\begin{scope}[shift={(4.8,-4.2)}]
\draw (-0.35,-0.35)--(-0.35,0.35) (-0.35,0.35)--(0.35,0.35) (0.35,0.35)--(0.35,-0.35) (0.35,-0.35)--(-0.35,-0.35) (0.35,0.35)--(0.6,0.62) (-0.35,-0.35)--(0.35,0.35);
\node[bulbw] at (-0.35,-0.35) {};
\node[bulbw] at (0.35,-0.35) {};
\node[bulbb] at (-0.35,0.35) {};
\node[bulbb] at (0.35,0.35) {};
\node[bulbb] at (0.6,0.62) {};
\node at (0,-0.85) {(6)};
\end{scope}
\begin{scope}[shift={(6.4,-4.2)}]
\draw (-0.35,-0.35)--(-0.35,0.35) (-0.35,0.35)--(0.35,0.35) (0.35,0.35)--(0.35,-0.35) (0.35,-0.35)--(-0.35,-0.35) (-0.35,0.35)--(-0.6,0.62) (-0.35,0.35)--(0.35,-0.35);
\node[bulbw] at (-0.35,-0.35) {};
\node[bulbw] at (0.35,-0.35) {};
\node[bulbb] at (-0.35,0.35) {};
\node[bulbb] at (0.35,0.35) {};
\node[bulbb] at (-0.6,0.62) {};
\node at (0,-0.85) {(6)};
\end{scope}
\begin{scope}[shift={(8,-4.2)}]
\draw (-0.35,-0.35)--(-0.35,0.35) (-0.35,0.35)--(0.35,0.35) (0.35,0.35)--(0.35,-0.35) (0.35,-0.35)--(-0.35,-0.35) (0.35,0.35)--(0.6,0.62) (-0.35,0.35)--(0.35,-0.35);
\node[bulbw] at (-0.35,-0.35) {};
\node[bulbw] at (0.35,-0.35) {};
\node[bulbb] at (-0.35,0.35) {};
\node[bulbb] at (0.35,0.35) {};
\node[bulbb] at (0.6,0.62) {};
\node at (0,-0.85) {(6)};
\end{scope}
\begin{scope}[shift={(9.6,-4.2)}]
\draw (-0.42,0)--(0,0.48) (0,0.48)--(0.42,0) (0.42,0)--(0,-0.48) (0,-0.48)--(-0.42,0) (0,0.48)--(-0.3,0.8) (-0.42,0)--(0.42,0);
\node[bulbw] at (-0.42,0) {};
\node[bulbw] at (0.42,0) {};
\node[bulbb] at (0,0.48) {};
\node[bulbb] at (0,-0.48) {};
\node[bulbb] at (-0.3,0.8) {};
\node at (0,-0.85) {(6)};
\end{scope}
\begin{scope}[shift={(11.2,-4.2)}]
\draw (-0.42,0)--(0,0.48) (0,0.48)--(0.42,0) (0.42,0)--(0,-0.48) (0,-0.48)--(-0.42,0) (-0.42,0)--(0,0) (0,0)--(0.42,0);
\node[bulbw] at (-0.42,0) {};
\node[bulbw] at (0.42,0) {};
\node[bulbb] at (0,0.48) {};
\node[bulbb] at (0,-0.48) {};
\node[bulbb] at (0,0) {};
\node at (0,-0.85) {(1)};
\end{scope}
\begin{scope}[shift={(12.8,-4.2)}]
\draw (-0.42,0)--(0,0.48) (0,0.48)--(0.42,0) (0.42,0)--(0,-0.48) (0,-0.48)--(-0.42,0) (0,0.48)--(-0.3,0.8) (0,0.48)--(0,-0.48);
\node[bulbw] at (-0.42,0) {};
\node[bulbw] at (0.42,0) {};
\node[bulbb] at (0,0.48) {};
\node[bulbb] at (0,-0.48) {};
\node[bulbb] at (-0.3,0.8) {};
\node at (0,-0.85) {(6)};
\end{scope}
\begin{scope}[shift={(14.4,-4.2)}]
\draw (-0.42,0)--(0,0.48) (0,0.48)--(0.42,0) (0.42,0)--(0,-0.48) (0,-0.48)--(-0.42,0) (0,0.48)--(0,0) (0,0)--(0,-0.48);
\node[bulbw] at (-0.42,0) {};
\node[bulbw] at (0.42,0) {};
\node[bulbb] at (0,0.48) {};
\node[bulbb] at (0,-0.48) {};
\node[bulbb] at (0,0) {};
\node at (0,-0.85) {(3)};
\end{scope}
\node[anchor=east,font=\bfseries] at (-0.9,-6.3) {7 edges};
\begin{scope}[shift={(0,-6.3)}]
\draw (-0.3,-0.4)--(-0.48,0.15) (-0.48,0.15)--(0,0.5) (0,0.5)--(0.48,0.15) (0.48,0.15)--(0.3,-0.4) (0.3,-0.4)--(-0.3,-0.4) (-0.3,-0.4)--(0,0.5) (-0.3,-0.4)--(0.48,0.15);
\node[bulbw] at (-0.3,-0.4) {};
\node[bulbw] at (0.3,-0.4) {};
\node[bulbb] at (-0.48,0.15) {};
\node[bulbb] at (0,0.5) {};
\node[bulbb] at (0.48,0.15) {};
\node at (0,-0.85) {(6)};
\end{scope}
\begin{scope}[shift={(1.6,-6.3)}]
\draw (-0.3,-0.4)--(-0.48,0.15) (-0.48,0.15)--(0,0.5) (0,0.5)--(0.48,0.15) (0.48,0.15)--(0.3,-0.4) (0.3,-0.4)--(-0.3,-0.4) (0.3,-0.4)--(0,0.5) (0.3,-0.4)--(-0.48,0.15);
\node[bulbw] at (-0.3,-0.4) {};
\node[bulbw] at (0.3,-0.4) {};
\node[bulbb] at (-0.48,0.15) {};
\node[bulbb] at (0,0.5) {};
\node[bulbb] at (0.48,0.15) {};
\node at (0,-0.85) {(6)};
\end{scope}
\begin{scope}[shift={(3.2,-6.3)}]
\draw (-0.3,-0.4)--(-0.48,0.15) (-0.48,0.15)--(0,0.5) (0,0.5)--(0.48,0.15) (0.48,0.15)--(0.3,-0.4) (0.3,-0.4)--(-0.3,-0.4) (-0.3,-0.4)--(0,0.5) (0.3,-0.4)--(0,0.5);
\node[bulbw] at (-0.3,-0.4) {};
\node[bulbw] at (0.3,-0.4) {};
\node[bulbb] at (-0.48,0.15) {};
\node[bulbb] at (0,0.5) {};
\node[bulbb] at (0.48,0.15) {};
\node at (0,-0.85) {(6)};
\end{scope}
\begin{scope}[shift={(4.8,-6.3)}]
\draw (-0.48,0)--(-0.3,0.48) (-0.3,0.48)--(0.3,0.48) (0.3,0.48)--(0.48,0) (0.48,0)--(0,-0.45) (0,-0.45)--(-0.48,0) (-0.48,0)--(0.3,0.48) (0.3,0.48)--(0,-0.45);
\node[bulbw] at (-0.48,0) {};
\node[bulbb] at (-0.3,0.48) {};
\node[bulbb] at (0.3,0.48) {};
\node[bulbw] at (0.48,0) {};
\node[bulbb] at (0,-0.45) {};
\node at (0,-0.85) {(6)};
\end{scope}
\begin{scope}[shift={(6.4,-6.3)}]
\draw (-0.48,0)--(-0.3,0.48) (-0.3,0.48)--(0.3,0.48) (0.3,0.48)--(0.48,0) (0.48,0)--(0,-0.45) (0,-0.45)--(-0.48,0) (-0.3,0.48)--(0.48,0) (-0.3,0.48)--(0,-0.45);
\node[bulbw] at (-0.48,0) {};
\node[bulbb] at (-0.3,0.48) {};
\node[bulbb] at (0.3,0.48) {};
\node[bulbw] at (0.48,0) {};
\node[bulbb] at (0,-0.45) {};
\node at (0,-0.85) {(6)};
\end{scope}
\begin{scope}[shift={(8,-6.3)}]
\draw (-0.48,0)--(-0.3,0.48) (-0.3,0.48)--(0.3,0.48) (0.3,0.48)--(0.48,0) (0.48,0)--(0,-0.45) (0,-0.45)--(-0.48,0) (-0.48,0)--(0.48,0) (-0.48,0)--(0.3,0.48);
\node[bulbw] at (-0.48,0) {};
\node[bulbb] at (-0.3,0.48) {};
\node[bulbb] at (0.3,0.48) {};
\node[bulbw] at (0.48,0) {};
\node[bulbb] at (0,-0.45) {};
\node at (0,-0.85) {(6)};
\end{scope}
\begin{scope}[shift={(9.6,-6.3)}]
\draw (-0.48,0)--(-0.3,0.48) (-0.3,0.48)--(0.3,0.48) (0.3,0.48)--(0.48,0) (0.48,0)--(0,-0.45) (0,-0.45)--(-0.48,0) (-0.48,0)--(0.48,0) (-0.3,0.48)--(0.48,0);
\node[bulbw] at (-0.48,0) {};
\node[bulbb] at (-0.3,0.48) {};
\node[bulbb] at (0.3,0.48) {};
\node[bulbw] at (0.48,0) {};
\node[bulbb] at (0,-0.45) {};
\node at (0,-0.85) {(6)};
\end{scope}
\begin{scope}[shift={(11.2,-6.3)}]
\draw (-0.48,0)--(-0.3,0.48) (-0.3,0.48)--(0.3,0.48) (0.3,0.48)--(0.48,0) (0.48,0)--(0,-0.45) (0,-0.45)--(-0.48,0) (-0.3,0.48)--(0,-0.45) (0.3,0.48)--(0,-0.45);
\node[bulbw] at (-0.48,0) {};
\node[bulbb] at (-0.3,0.48) {};
\node[bulbb] at (0.3,0.48) {};
\node[bulbw] at (0.48,0) {};
\node[bulbb] at (0,-0.45) {};
\node at (0,-0.85) {(6)};
\end{scope}
\begin{scope}[shift={(12.8,-6.3)}]
\draw (-0.42,-0.42)--(-0.42,0.42) (-0.42,0.42)--(0.42,0.42) (0.42,0.42)--(0.42,-0.42) (0.42,-0.42)--(-0.42,-0.42) (-0.42,-0.42)--(0.42,0.42) (-0.42,-0.42)--(0.17,-0.17) (0.17,-0.17)--(0.42,0.42);
\node[bulbw] at (-0.42,-0.42) {};
\node[bulbw] at (0.42,-0.42) {};
\node[bulbb] at (-0.42,0.42) {};
\node[bulbb] at (0.42,0.42) {};
\node[bulbb] at (0.17,-0.17) {};
\node at (0,-0.85) {(3)};
\end{scope}
\begin{scope}[shift={(14.4,-6.3)}]
\draw (-0.42,-0.42)--(-0.42,0.42) (-0.42,0.42)--(0.42,0.42) (0.42,0.42)--(0.42,-0.42) (0.42,-0.42)--(-0.42,-0.42) (-0.42,0.42)--(0.42,-0.42) (-0.42,0.42)--(-0.17,-0.17) (-0.17,-0.17)--(0.42,-0.42);
\node[bulbw] at (-0.42,-0.42) {};
\node[bulbw] at (0.42,-0.42) {};
\node[bulbb] at (-0.42,0.42) {};
\node[bulbb] at (0.42,0.42) {};
\node[bulbb] at (-0.17,-0.17) {};
\node at (0,-0.85) {(3)};
\end{scope}
\begin{scope}[shift={(0,-8.4)}]
\draw (-0.48,0)--(0.48,0) (-0.48,0)--(0,0.5) (0,0.5)--(0.48,0) (-0.48,0)--(0,0.2) (0,0.2)--(0.48,0) (-0.48,0)--(0,-0.42) (0,-0.42)--(0.48,0);
\node[bulbw] at (-0.48,0) {};
\node[bulbw] at (0.48,0) {};
\node[bulbb] at (0,0.5) {};
\node[bulbb] at (0,0.2) {};
\node[bulbb] at (0,-0.42) {};
\node at (0,-0.85) {(1)};
\end{scope}
\begin{scope}[shift={(1.6,-8.4)}]
\draw (-0.55,0)--(0,0.5) (0,0.5)--(0.55,0) (0.55,0)--(0,-0.5) (0,-0.5)--(-0.55,0) (0,0.5)--(0,-0.5) (0,0.5)--(0.22,0) (0.22,0)--(0,-0.5);
\node[bulbw] at (-0.55,0) {};
\node[bulbw] at (0.55,0) {};
\node[bulbb] at (0,0.5) {};
\node[bulbb] at (0,-0.5) {};
\node[bulbb] at (0.22,0) {};
\node at (0,-0.85) {(3)};
\end{scope}
\end{tikzpicture}
\end{center}
\caption{The bulbs with three non-pole vertices, with 5, 6 and 7 edges, drawn as in \autoref{fig:bulbs_two_vertices}. The numbers of labelings add up to 39, 100 and 58, the coefficients in the term $(58y^7+100y^6+39y^5)\frac{x^3}{3!}$ of $\mathsf{B}(x,y)$. Up to isomorphism, there are 7, 19 and 12 bulbs with 5, 6 and 7 edges, which gives the term $(12y^7+19y^6+7y^5)x^3$ of $\mathsf{B}_{u}(x,y)$.}
\label{fig:bulbs_three_vertices}
\end{figure}
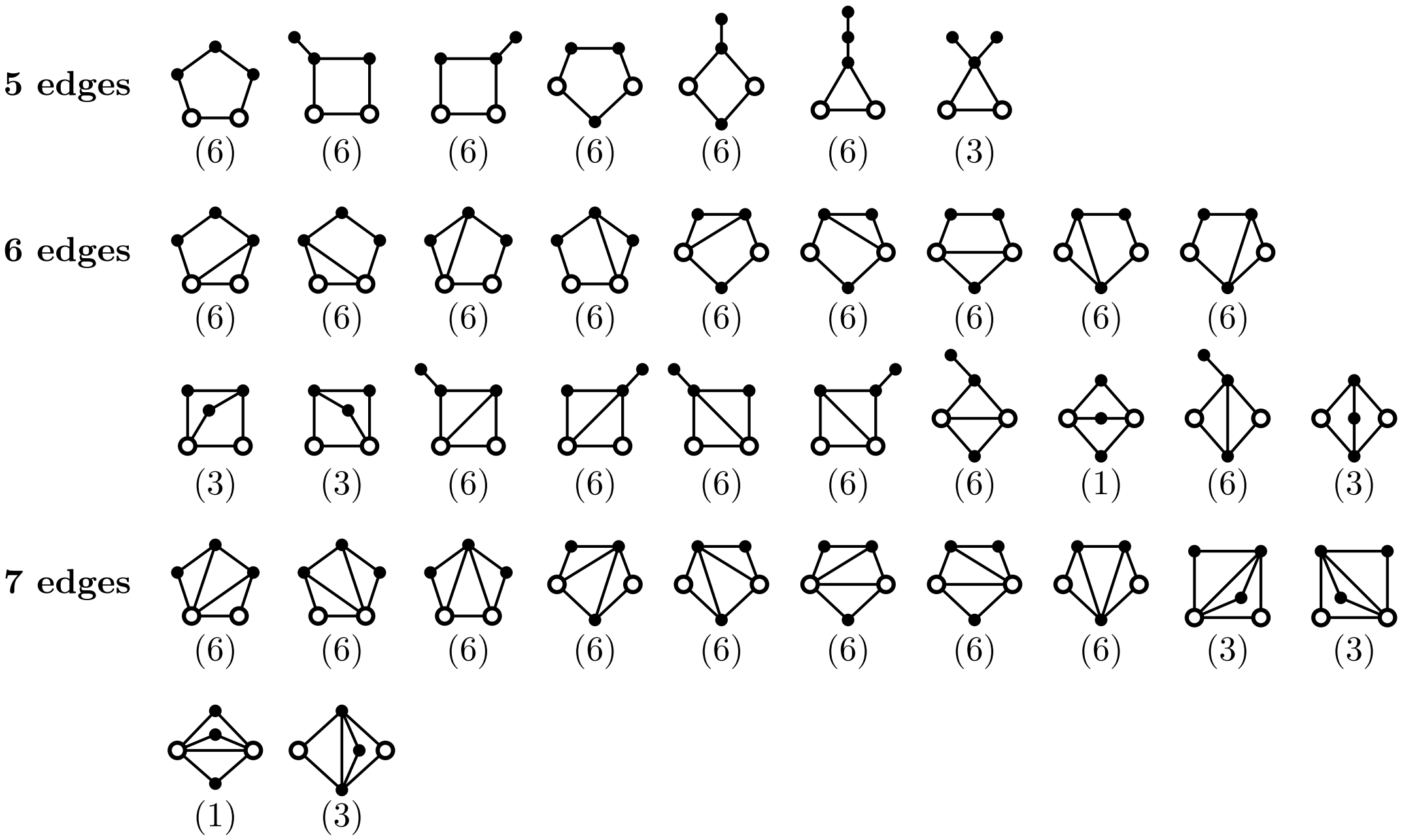

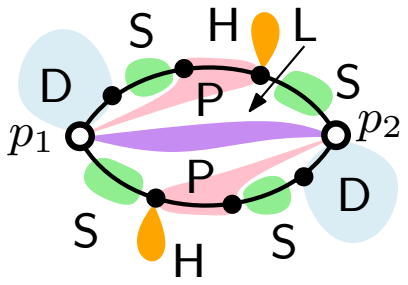
\autoref{fig:bulbs_two_vertices} and \autoref{fig:bulbs_three_vertices} show all bulbs with two and with three non-pole vertices, together with the number of labelings of each bulb. These numbers add up to the coefficients $6y^{5}+5y^{4}$ of $\frac{x^{2}}{2!}$ and $58y^{7}+100y^{6}+39y^{5}$ of $\frac{x^{3}}{3!}$ in the generating function $\mathsf{B}(x,y)$ of bulbs, which is the sum of $y$ and of the generating functions of all cases.

\subsection{The counted structures are bulbs}\label{sec:bulbs_converse}

\paragraph{Layouts of bulbs.}
To prove that a 2-graph $(B,p_{1},p_{2})$ is an abstract bulb, we give a layout of $B$.
Let $\sigma=\langle v_{1},\ldots,v_{n}\rangle$ be a complete layout of $B$. For $i\in[n]$, we call a vertex of $\{v_{1},\ldots,v_{i}\}$ \emph{active at step $i$} if it is $p_{1}$ or if it has a neighbor in $\{v_{i+1},\ldots,v_{n}\}$.

The next lemma reduces the proof that a 2-graph $(B,p_{1},p_{2})$ is an abstract bulb to the construction of a layout of $B$ that starts with $p_{2}$ and in which at most two vertices are active at each step.
It follows from \autoref{lem:bulb_characterization}.

\begin{lemma}\label{lem:bulb_layout}
Let $(B,p_{1},p_{2})$ be a 2-graph such that $B$ is connected, $p_{1}$ and $p_{2}$ are not cut vertices of $B$, and $p_{1}$ and $p_{2}$ belong to a common 2-connected block of $B$. If $B$ has a complete layout that starts with $p_{2}$ and in which at most two vertices are active at each step, then $(B,p_{1},p_{2})$ is an abstract bulb. The same holds with $p_{1}$ and $p_{2}$ exchanged.
\end{lemma}

\begin{proof}
Let $G$ be the graph obtained from $B$ by adding two adjacent vertices $s,s'$ that are both adjacent to $p_{2}$, and two adjacent vertices $t,t'$ that are both adjacent to $p_{1}$. Let $\sigma=\langle v_{1},\ldots,v_{n}\rangle$ be the layout of the statement, with $v_{1}=p_{2}$, and let $\tau=\langle s,s',v_{1},\ldots,v_{n},t,t'\rangle$.
The support of $s'$ in $\tau$ is $\{s\}$ and the support of $v_{1}$ is $\{s,s'\}$. For $2\leq i\leq n$, the support of $v_{i}$ is the set of vertices active at step $i-1$: the vertices $s$ and $s'$ have all their neighbors in $\{s,s',v_{1}\}$, and $p_{1}$, once placed, has the neighbors $t$ and $t'$ after it. The supports of $t$ and $t'$ are $\{p_{1}\}$ and $\{p_{1},t\}$.
So $\tau$ has pathwidth at most two, and $\pw(G)\leq2$ by \autoref{prop:pw_layouts}. By \autoref{lem:bulb_characterization}, $(B,p_{1},p_{2})$ is an abstract bulb. Exchanging $p_{1}$ and $p_{2}$ does not change $G$, which proves the last sentence of the lemma.
\end{proof}

We place the vertices of implants as follows.
Let $(F,v)$ be a rooted caterpillar. As $(F,v)$ does not contain \raisebox{-.4ex}{\dispg{.6}{rroot1}} as a rooted minor and $F$ is connected, $F$ is a tree. We root $F$ at $v$. If two vertices $a$ and $b$ of $F$ have a child and neither of them is on the path of $F$ from $v$ to the other, then let $w$ be the last common vertex of the paths from $v$ to $a$ and to $b$; contracting the path from $v$ to $w$, contracting the path from $w$ through $a$ to a child of $a$, and the path from $w$ through $b$ to a child of $b$, to paths of length two, and deleting the other vertices gives \raisebox{-.4ex}{\dispg{.6}{catobs2}} as a rooted minor, a contradiction. So the vertices of $F$ that have a child lie on a path $v=s_{0},s_{1},\ldots,s_{k}$, and every other vertex of $F$ is a leaf adjacent to some $s_{j}$.
\emph{Placing $F$ before $v$} means placing, right before $v$, the vertices $s_{k},s_{k-1},\ldots,s_{1}$, each followed by its leaves, and placing the leaves adjacent to $v$ right after $v$. \emph{Placing $F$ after $v$} means placing the leaves adjacent to $v$ right after $v$ and, at some later step, the vertices $s_{1},s_{2},\ldots,s_{k}$, each followed by its leaves.
In the first case, during the placement of $F$, the only active vertex of $F$ is the last placed vertex $s_{j}$: the vertex $s_{j+1}$ has all its neighbors placed once $s_{j}$ is placed. In the second case, if $v$ has no unplaced neighbor outside $F$ when $s_{1}$ is placed, the same holds.
So, in both cases, the number of active vertices during the placement of $F$ is at most one plus the number of active vertices not in $F$, which does not change during this placement (in the first case, the vertices not in $F$ that are active before $v$; in the second case, the active vertices other than $v$).
The leaves of the lock on a vertex $v$ are placed right after $v$ (when the implant on $v$ is a lock), and a vertex of degree two of the central block that is not on the cycle formed by the ${\bf B}$-paths is placed right after its second neighbor. These vertices are never active.

\paragraph{The two-path layout.}
Let $(B,p_{1},p_{2})$ be a 2-graph with the structure of a 2-bulb described in \autoref{sec:structure_of_bulbs}: two internally vertex-disjoint $(p_{1},p_{2})$-paths $X$ and $Y$, whose union is a cycle $C$, chords of $C$ of length at most two whose middle vertices have degree two in $B$, and implants on the non-pole vertices of $C$. Lateral links and bases are defined as in \autoref{sec:central_block}, with $X$ and $Y$ in place of $P_{\rm up}$ and $P_{\rm down}$.
For $a,b\in V(X)$, we denote by $X[a,b]$ the subpath of $X$ between $a$ and $b$, and similarly for $Y$.
Let $z_{X}$ be an internal vertex of $X$ and let $z_{Y}$ be $p_{2}$ or an internal vertex of $Y$.
The layout $\Omega(X,z_{X};Y,z_{Y})$ of $B$ is the concatenation of the following blocks.
\begin{itemize}
\item[$(\Omega_{0})$] The vertex $p_{2}$.
\item[$(\Omega_{1})$] If $z_{Y}\neq p_{2}$: the $p_{2}$-base $b$ of $Y$, preceded by one rooted caterpillar of the implant on $b$ placed before $b$ if this implant is not a lock; the internal vertices of the $p_{2}$-lateral link of $Y$; then the vertices of $Y$ that follow $b$, in the order of $Y$ from $p_{2}$ to $p_{1}$, up to $z_{Y}$.
\item[$(\Omega_{2})$] If $z_{Y}=p_{2}$: the same for $X$ and $z_{X}$, starting with the $p_{2}$-base of $X$. If $z_{Y}\neq p_{2}$: the vertices of $X$ from the neighbor of $p_{2}$ up to $z_{X}$, in the order of $X$.
\item[$(\Omega_{3})$] The vertices of $Y$ that follow $z_{Y}$, up to the neighbor of $p_{1}$ on $Y$, in the order of $Y$ (if $z_{Y}=p_{2}$: all internal vertices of $Y$).
\item[$(\Omega_{4})$] The vertex $p_{1}$.
\item[$(\Omega_{5})$] The vertices of $X$ that follow $z_{X}$, up to the neighbor of $p_{1}$ on $X$, in the order of $X$; then the remaining rooted caterpillar of the implant on the $p_{1}$-base of $X$, placed after it, if this implant is not a lock.
\end{itemize}
In all blocks, the leaves of locks and the middle vertices of chords are placed as described above.
We use the following conditions.
\begin{itemize}
\item[(H1)] Every chord of $C$ has one endpoint at a pole and the other endpoint at an internal vertex of $X$ or of $Y$; that is, there are no crossing chords and no horizontal chords.
\item[(H2)] Every chord with endpoint $p_{1}$ has its other endpoint in $X[z_{X},p_{1}]$.
\item[(H3)] If $z_{Y}=p_{2}$, every chord with endpoint $p_{2}$ has its other endpoint in $X[p_{2},z_{X}]$, and $z_{X}$ is the $p_{2}$-base of $X$ or lies between this base and $p_{1}$. If $z_{Y}\neq p_{2}$, every chord with endpoint $p_{2}$ has its other endpoint in $Y[p_{2},z_{Y}]$, and $z_{Y}$ is the $p_{2}$-base of $Y$ or lies between this base and $p_{1}$.
\item[(H4)] The $p_{1}$-base of $X$ is $z_{X}$ or lies between $z_{X}$ and $p_{1}$. Every implant is a lock, except possibly: the implant on the $p_{2}$-base of $Y$ if $z_{Y}\neq p_{2}$, or of $X$ if $z_{Y}=p_{2}$, which may be a rooted caterpillar; and the implant on the $p_{1}$-base of $X$, which may be a rooted caterpillar, or a rooted double caterpillar if $z_{Y}=p_{2}$ and this base is also the $p_{2}$-base of $X$. The implant on $z_{X}$ is a lock, unless $z_{X}$ is the $p_{1}$-base of $X$, or $z_{Y}=p_{2}$ and $z_{X}$ is the $p_{2}$-base of $X$.
\end{itemize}

The next lemma shows that, under (H1)--(H4), the layout $\Omega(X,z_{X};Y,z_{Y})$ satisfies the condition of \autoref{lem:bulb_layout}.
It is used for the structures of Subcase I.$\alpha$.

\begin{lemma}\label{lem:two_path_layout}
Under (H1)--(H4), at most two vertices are active at each step of $\Omega(X,z_{X};Y,z_{Y})$.
\end{lemma}

\begin{proof}
By the rules of placement above, leaves of locks and middle vertices of chords are never active, and, during the placement of a rooted caterpillar of an implant that is not a lock, at most one of its vertices is active. So at most two vertices are active during this placement, provided that at most one other vertex is active then; we check below that this is the case. So we only follow the vertices of $C$.
In $(\Omega_{0})$, only $p_{2}$ is active.

Suppose first that $z_{Y}\neq p_{2}$. In $(\Omega_{1})$, the first rooted caterpillar is placed when only $p_{2}$ is active. Then $b$ is placed, and the active vertices are $p_{2}$ and $b$. The internal vertices of the $p_{2}$-lateral link of $Y$ are placed after their two neighbors $p_{2}$ and $b$, so they are never active. When a vertex $y$ of $Y$ that follows $b$ is placed, the vertex of $Y$ before $y$, in the order of $Y$ from $p_{2}$ to $p_{1}$, has no unplaced neighbor: by (H1)--(H4), its neighbors are its two neighbors on $Y$, the vertices of its implant (the leaves of its lock, or, for $b$, the rooted caterpillar placed before $b$), and possibly $p_{2}$ and middle vertices of chords with endpoint $p_{2}$, which are placed. So the active vertices are then $p_{2}$ and $y$.
In $(\Omega_{2})$, by (H3), the neighbor $x$ of $p_{2}$ on $X$ is the last unplaced neighbor of $p_{2}$, so, once $x$ is placed, the active vertices are $z_{Y}$ and $x$ (the vertices of $Y$ placed before $z_{Y}$ have no unplaced neighbor). The same holds for the next vertices of $X$, by (H1)--(H4): a vertex of $X$ placed before $z_{X}$ is not an endpoint of a chord (by (H2) and (H3)), and its implant is a lock (by (H4)).
If $z_{Y}=p_{2}$, then in $(\Omega_{2})$, as in $(\Omega_{1})$ above, the active vertices are $p_{2}$ and at most one vertex of $X$; one rooted caterpillar of the implant on the $p_{2}$-base of $X$ is placed when only $p_{2}$ is active.

In $(\Omega_{3})$, once the first vertex $y$ is placed, $z_{Y}$ has no unplaced neighbor if $z_{Y}\neq p_{2}$, and, if $z_{Y}=p_{2}$, then $y$ is the last unplaced neighbor of $p_{2}$, by (H3). The vertices of $X$ placed before $z_{X}$ have no unplaced neighbor. So the active vertices are $z_{X}$ and $y$, and the same holds for the next vertices of $Y$: by (H1)--(H3), no vertex placed in $(\Omega_{3})$ is an endpoint of a chord, and by (H4) its implant is a lock.
If $Y$ is the edge $p_{1}p_{2}$ (so $z_{Y}=p_{2}$ and $(\Omega_{3})$ is empty), the active vertices before $(\Omega_{4})$ are $p_{2}$ and $z_{X}$.

In $(\Omega_{4})$, the neighbor of $p_{1}$ on $Y$ (or $p_{2}$, if $Y$ is the edge $p_{1}p_{2}$) has no unplaced neighbor left, so the active vertices are $z_{X}$ and $p_{1}$.

In $(\Omega_{5})$, when a vertex $x$ is placed, let $w$ be the vertex of $X$ before it ($w=z_{X}$ for the first vertex of this block). By (H1), the chords with endpoint $w$ end at poles, which are placed, and so are their middle vertices. By (H4), the implant on $w$ is a lock, or $w$ is the $p_{2}$-base of $X$, whose rooted caterpillar is placed before it in $(\Omega_{2})$, or $w$ is the $p_{1}$-base of $X$. So, once $x$ is placed, $w$ has no unplaced neighbor, unless $w$ is the $p_{1}$-base of $X$ and its implant is not a lock; then $x$ is the internal vertex of the $p_{1}$-lateral link of $X$, which has degree two in $B$ and has no unplaced neighbor. So the active vertices are $p_{1}$ and $x$, or $p_{1}$ and the $p_{1}$-base of $X$. After the last vertex of $X$, the $p_{1}$-base of $X$ has no unplaced neighbor outside its implant, and its remaining rooted caterpillar is placed when only $p_{1}$ is active besides it. If the $p_{1}$-base is $z_{X}$, then $(\Omega_{5})$ consists of the internal vertices of the $p_{1}$-lateral link of $X$, which are never active, followed by this rooted caterpillar.
\end{proof}

\paragraph{The paths and doors of the construction.}
Let $(B,p_{1},p_{2})$ be a structure counted in a case, built from the objects of \autoref{tab:labelled_basic_gf} as in the figure of the case. Let $X_{\rm up}$ and $X_{\rm down}$ be the two $(p_{1},p_{2})$-\emph{paths of the construction}, named as in the description of the case. In II.$\alpha$ and II.$\beta$, the $(p_{1},p_{2})$-paths of length two whose middle vertex has degree two in $B$ are counted together, as a set. There, the paths of length two among $X_{\rm up}$ and $X_{\rm down}$ (both in II.$\alpha$, and $X_{\rm down}$ in II.$\beta$, where $X_{\rm up}$ is the long path) are chosen among the $(p_{1},p_{2})$-paths of length two so that every middle vertex of degree more than two of a $(p_{1},p_{2})$-path of length two is on $X_{\rm up}$ or on $X_{\rm down}$. Let $C=X_{\rm up}\cup X_{\rm down}$. Until the last paragraph of this subsection, we also call $X_{\rm up}$ and $X_{\rm down}$ the ${\bf B}$-paths of the structure, and we also write $P_{\rm up}$ and $P_{\rm down}$ for them; the last paragraph shows that they are a choice of the ${\bf B}$-paths of the bulb.

By construction, the chords of $C$ are the paths of the links of the construction that are not subpaths of $C$: the links of the pencils, the links of the 2-doors that are strong links, the crossing links, and, in Case~II, the horizontal link. So every chord of $C$ has length at most two, and the middle vertex of every chord of length two has degree two in $B$. The endpoints of a chord of length two are not consecutive on $C$. Indeed, the endpoints of a crossing chord are internal vertices of different paths; a horizontal chord joins $p_{1}$ and $p_{2}$, and, in Case~II, $X_{\rm up}$ and $X_{\rm down}$ have length at least two; a chord in the link of a 2-door joins the pole of the door to its base, which is at distance two from the pole on its path; and, by the descriptions of the cases, a pencil at a pole $p_{i}$ comes, on its path, after the door at $p_{i}$ counted by a factor $\genf{D}$, $\genf{D}_{0}$ or $\genf{D}^{*}$ and a sequence of locks, which has at least one edge, so the links of the pencil end at distance at least two from $p_{i}$.

The up and down links, the lateral links and their bases, the pencils and the doors of the structure are defined as in \autoref{sec:central_block} and \autoref{sec:bulb_outside_central_block}, with $X_{\rm up}$ and $X_{\rm down}$ in place of $P_{\rm up}$ and $P_{\rm down}$, as in the two-path layout. These definitions do not use that the structure is a bulb. The \emph{doors of the construction} are the doors counted by the factors $\genf{D}$, $\genf{D}_{0}$, $\genf{D}_{1}$, $\genf{D}_{2}$, $\genf{D}^{*}$, $\genf{D}_{1}^{*}$ and $\genf{D}_{2}^{*}$, and the doors that a case forms from a factor that counts a link from a pole to a vertex $q$ of its path ($y$, $xy^{2}$, $\genf{L}$, $\genf{L}_{2}$ or $\genf{L}^{*}$) and the implant on $q$, such as $\genf{L}\genf{R}_{2}$ in I.$\beta$.2.1.b.ii, or the two edges and the implant on the middle vertex of $P_{\rm up}$ in I.$\alpha$.2.2.a; such a link and implant form a door of the construction when they form a door, that is, unless the link is a single edge and the implant has no edge. The link counted by the factor $y+xy^{2}$ in I.$\beta$.2.2.a.ii.x and I.$\beta$.2.2.b.ii.x is not part of a door of the construction, although the figures of these cases shade it, with the lock on its endpoint, as a door. A 2-door of the construction whose link is a strong link gives a lateral link of case~(i), and the other up and down links of its path at the same pole end farther from the pole, so the pencils of the structure are those of the construction. A 1-door of the construction gives a lateral link of case~(ii), as the implant on its base has an edge, so this base has degree at least three in $B$. A 2-door of the construction whose link is a single path of length two gives a lateral link of case~(iii), as no chord with endpoint at its pole ends at its base, except when the path of this door has length three and its two internal vertices have degree two in $B$; then this path has no door, which happens only in II.$\gamma$.2, as explained there. So, apart from this exception, at a pole where a path of the construction has a door of the construction, the lateral link, the base and the door of the structure are those of the construction.

Now let $Z$ be a path of the construction with at least one internal vertex (in Case~II, of length at least three), and let $p_{i}$ be a pole at which $Z$ has no door of the construction. In the construction, every chord with endpoint $p_{i}$ that is not a horizontal chord belongs to a pencil at $p_{i}$ or to the link of a door of the construction at $p_{i}$, and every pencil at $p_{i}$ comes, on its path, after a door of the construction at $p_{i}$. So no chord of $C$ joins $p_{i}$ to an internal vertex of $Z$, and the lateral link of $Z$ at $p_{i}$ is of case~(ii) or case~(iii): it is an edge or a path of length two, and its base $q$ is at distance at most two from $p_{i}$ on $Z$. By the generating functions of the cases, every implant of the construction that is not a lock is on the base of a door of the construction, or, in Case~II, on the internal vertex of a path of length two. Hence the door of $Z$ at $p_{i}$ is trivial or does not exist, unless $q$ is the base of the door of the construction at the other pole of $Z$ and the implant on $q$ is not a lock. In this last case, the subpath of $Z$ from $p_{i}$ to $q$ is an edge or a path of length two whose middle vertex has degree two in $B$, and the door of $Z$ at $p_{i}$ is strong, collides with the door at the other pole, and does not stay at $p_{i}$, as in the special case of II.$\beta$. The generating functions allow this only in I.$\alpha$.3.2, I.$\alpha$.3.3, I.$\beta$.2.2.c.iii, I.$\beta$.2.2.c.iv, I.$\beta$.3.1.b, I.$\beta$.3.1.c, I.$\beta$.3.2.c, I.$\beta$.3.2.d, II.$\beta$.1.2, II.$\gamma$.1.2, II.$\gamma$.1.3 and II.$\gamma$.2.

It follows that a path of the construction (in Case~II, of length at least three) has a strong door if and only if it has a strong door of the construction, and that every strong door that stays at its pole is a door of the construction. In Case~II, let $Z$ be a path of the construction of length two, with internal vertex $x$. By construction, no chord ends at $x$, so, by case~(ii) of the definition of lateral links, $x$ is the base of $Z$ at both poles. If the implant on $x$ is not a lock, then both doors of $Z$ exist and collide. So no strong door of $Z$ stays at its pole.

\paragraph{The structures of Subcase I.$\alpha$ are bulbs.}
Let $(B,p_{1},p_{2})$ be a structure counted in a case of Subcase I.$\alpha$, built from the objects of \autoref{tab:labelled_basic_gf} as in the figure of the case, with the ${\bf B}$-paths named as in the description of the case. By construction, $B$ is connected, $p_{1}$ and $p_{2}$ are not cut vertices of $B$, and they belong to the 2-connected block formed by the two ${\bf B}$-paths and the chords. The structures of Case~I have no horizontal chord, and those of Subcase I.$\alpha$ have no crossing link, so (H1) holds. By \autoref{lem:bulb_layout} and \autoref{lem:two_path_layout}, it is enough to choose $X$, $Y$, $z_{X}$ and $z_{Y}$ such that (H2)--(H4) hold. When a case contains two configurations that differ by the exchange of $p_{1}$ and $p_{2}$, we treat the one shown in the figure; the other one follows from the last sentence of \autoref{lem:bulb_layout}. Here and in the rest of this subsection, except in its last paragraph, we use only the properties of the structures that the descriptions of the cases state, that hold by construction, or that the paragraph on the paths and doors of the construction proves from the definitions; in particular, the lateral links, the bases, the pencils and the strong doors that stay at their poles are those of the construction, with the exceptions described in that paragraph. The results of \autoref{sec:structure_of_bulbs}, which are proved for bulbs, are applied to the structures only in the last paragraph, after the structures have been shown to be bulbs.

\begin{itemize}
\item I.$\alpha$.1. Let $X$ be a ${\bf B}$-path with an internal vertex, $Y$ the other one, $z_{X}$ the $p_{1}$-base of $X$, and $z_{Y}=p_{2}$. There are no chords, and all implants are locks. The $p_{1}$-base of $X$ is the $p_{2}$-base of $X$ or lies between this base and $p_{1}$: each base is at distance at most two from its pole, so otherwise $X$ has exactly two internal vertices and both lateral links of $X$ are of case~(iii), as there are no chords; then both internal vertices have degree two in $B$, and case~(ii) applies instead, a contradiction.

\item I.$\alpha$.2. Let $X=P_{\rm up}$, $Y=P_{\rm down}$ and $z_{Y}=p_{2}$. As $P_{\rm down}$ is empty, no chord has an endpoint on it, and its implants are locks. The chords are the chords of the links of the pencils of $P_{\rm up}$ and the chords of its lateral links of case~(i). We choose $z_{X}$ as follows.
\begin{itemize}
\item[--] I.$\alpha$.2.1.a: the vertex $q_{\rm last}$ of the $p_{1}$-up-pencil; in I.$\alpha$.2.1.a.ii, this is the common vertex of the two pencils.
\item[--] I.$\alpha$.2.1.b, with the pencil at $p_{1}$ as in the figure: the vertex $q_{\rm last}$ of this pencil.
\item[--] I.$\alpha$.2.2.a, I.$\alpha$.2.2.b.ii and I.$\alpha$.2.2.c.ii: the up-colliding base.
\item[--] I.$\alpha$.2.2.b.i, I.$\alpha$.2.2.c.i and I.$\alpha$.2.2.d: the $p_{1}$-up-base.
\end{itemize}
By the description of the case, the non-pole endpoints of the links of the $p_{1}$-up-pencil are at least as close to $p_{1}$ as those of the $p_{2}$-up-pencil, and the chords of a lateral link of case~(i) end at its base. The vertex $z_{X}$ is the $p_{2}$-up-base or lies between this base and $p_{1}$: in I.$\alpha$.2.1, as the $p_{2}$-up-base is at least as close to $p_{2}$ as the vertex $q_{\rm last}$ of the $p_{1}$-up-pencil; in I.$\alpha$.2.2.b.i, I.$\alpha$.2.2.c.i and I.$\alpha$.2.2.d, as the two up-bases are different, each of them is at distance at most two from its pole, and the two up-doors are 1-doors if $P_{\rm up}$ has length three. So (H2) and (H3) hold. In I.$\alpha$.2.1, the implants are locks except on the two up-bases, where they are rooted caterpillars; the implant on $q_{\rm last}$ is a lock, except in the summand $\genf{R}_{1}y\genf{L}$ of I.$\alpha$.2.1.b, where $q_{\rm last}$ is the $p_{2}$-up-base. In I.$\alpha$.2.2, the implants are locks except on the up-bases, and on the up-colliding base the implant is a rooted double caterpillar (I.$\alpha$.2.2.a, I.$\alpha$.2.2.b.ii and I.$\alpha$.2.2.c.ii). So (H4) holds.

\item I.$\alpha$.3. Let $X=P_{\rm up}$ and $Y=P_{\rm down}$, with the pencil or strong door at $p_{1}$ on $P_{\rm up}$ as in the figures, and choose:
\begin{itemize}
\item[--] I.$\alpha$.3.1: $z_{X}$ the vertex $q_{\rm last}$ of the $p_{1}$-up-pencil and $z_{Y}$ the vertex $q_{\rm last}$ of the $p_{2}$-down-pencil;
\item[--] I.$\alpha$.3.2: $z_{X}$ the vertex $q_{\rm last}$ of the $p_{1}$-up-pencil and $z_{Y}$ the $p_{2}$-down-base;
\item[--] I.$\alpha$.3.3: $z_{X}$ the $p_{1}$-up-base and $z_{Y}$ the $p_{2}$-down-base.
\end{itemize}
In the three cases, the subpath of $P_{\rm up}$ from $z_{X}$ to $p_{2}$ and the subpath of $P_{\rm down}$ from $p_{1}$ to $z_{Y}$ are sequences of locks (the factors $\genf{S}$ of the figures), so every chord with endpoint $p_{1}$ ends in $X[z_{X},p_{1}]$ and every chord with endpoint $p_{2}$ ends in $Y[p_{2},z_{Y}]$. The vertex $z_{Y}$ is the $p_{2}$-down-base or lies between this base and $p_{1}$, as the $p_{2}$-down-base is closer to $p_{2}$ than the vertices of the $p_{2}$-down-pencil. This gives (H2) and (H3). All doors are normal, and the implants are locks except on the $p_{1}$-up-base and the $p_{2}$-down-base (on the common base, if the down-doors collide in I.$\alpha$.3.2); the implant on $q_{\rm last}$ is a lock. So (H4) holds.
\end{itemize}

\paragraph{The layout with crossing links.}
Let $(B,p_{1},p_{2})$ be a 2-graph with the structure of a 2-bulb described in \autoref{sec:structure_of_bulbs}, with ${\bf B}$-paths $P_{\rm up}$ and $P_{\rm down}$, and with at least one crossing link. We assume that the crossing links are pairwise parallel, and that every chord of the cycle $P_{\rm up}\cup P_{\rm down}$ that is neither a crossing chord nor a horizontal chord has one endpoint at a pole and the other endpoint at an internal vertex of $P_{\rm up}$ or of $P_{\rm down}$; for bulbs, these are facts of \autoref{sec:central_block}. Let ${\bf L}_{1},\ldots,{\bf L}_{m}$ be its crossing links, ordered from the leftmost one ${\bf L}_{1}$ to the rightmost one ${\bf L}_{m}$, which is possible because they are parallel. For $Z\in\{P_{\rm up},P_{\rm down}\}$, let $l_{Z}$ and $r_{Z}$ be the endpoints of ${\bf L}_{1}$ and of ${\bf L}_{m}$ on $Z$.
Let $P,P'\in\{P_{\rm up},P_{\rm down}\}$, and let $Q$ and $Q'$ be the ${\bf B}$-paths different from $P$ and from $P'$, respectively.
The layout $\Lambda(P,P')$ of $B$ is the concatenation of the following blocks.
\begin{itemize}
\item[$(\Lambda_{0})$] The vertex $p_{2}$.
\item[$(\Lambda_{1})$] The $p_{2}$-base $b$ of $P$, preceded by one rooted caterpillar of the implant on $b$ placed before $b$ if this implant is not a lock; the internal vertices of the $p_{2}$-lateral link of $P$; then the vertices of $P$ that follow $b$, in the order of $P$ from $p_{2}$ to $p_{1}$, up to $r_{P}$.
\item[$(\Lambda_{2})$] The vertices of $Q$ from the neighbor of $p_{2}$ up to $r_{Q}$, in the order of $Q$.
\item[$(\Lambda_{3})$] For $j=m-1,\ldots,1$: the vertices of $P_{\rm up}$ that follow the endpoint of ${\bf L}_{j+1}$ on $P_{\rm up}$, up to the endpoint of ${\bf L}_{j}$ on $P_{\rm up}$, and then the vertices of $P_{\rm down}$ that follow the endpoint of ${\bf L}_{j+1}$ on $P_{\rm down}$, up to the endpoint of ${\bf L}_{j}$ on $P_{\rm down}$, in the order of these paths (there are none if the two endpoints coincide).
\item[$(\Lambda_{4})$] The vertices of $Q'$ that follow $l_{Q'}$, up to the neighbor of $p_{1}$ on $Q'$, in the order of $Q'$.
\item[$(\Lambda_{5})$] The vertex $p_{1}$.
\item[$(\Lambda_{6})$] The vertices of $P'$ that follow $l_{P'}$, up to the neighbor of $p_{1}$ on $P'$, in the order of $P'$; then the remaining rooted caterpillar of the implant on the $p_{1}$-base of $P'$, placed after it, if this implant is not a lock.
\end{itemize}
As before, the leaves of locks and the middle vertices of chords are placed right after their root and their second endpoint. The $p_{2}$-base of $P$ is $r_{P}$ or lies between $p_{2}$ and $r_{P}$, because it is at distance at most two from $p_{2}$ on $P$ and the vertices between $p_{2}$ and this base have degree two; similarly, the $p_{1}$-base of $P'$ is $l_{P'}$ or lies between $l_{P'}$ and $p_{1}$.
We use the following conditions.
\begin{itemize}
\item[(J1)] There is no horizontal chord.
\item[(J2)] Every chord with endpoint $p_{2}$ has its other endpoint in $P[p_{2},r_{P}]$, and every chord with endpoint $p_{1}$ has its other endpoint in $P'[l_{P'},p_{1}]$.
\item[(J3)] Every implant is a lock, except possibly the implant on the $p_{2}$-base of $P$ and the implant on the $p_{1}$-base of $P'$, which may be rooted caterpillars, and, if $P=P'$ and the two bases of $P$ coincide, the implant on this common base, which may be a rooted double caterpillar.
\end{itemize}

The next lemma is the version of \autoref{lem:two_path_layout} for the layout $\Lambda(P,P')$, under (J1)--(J3).
It is used for the structures of Subcase I.$\beta$.

\begin{lemma}\label{lem:crossing_layout}
Under (J1)--(J3), at most two vertices are active at each step of $\Lambda(P,P')$.
\end{lemma}

\begin{proof}
As in the proof of \autoref{lem:two_path_layout}, we follow the vertices of the two ${\bf B}$-paths. By the assumptions on $(B,p_{1},p_{2})$, the chords that are not crossing chords have one endpoint at a pole, and by (J2) the internal vertices of $P_{\rm up}$ and $P_{\rm down}$ that are not between $p_{2}$ and $r_{P}$ on $P$, or between $l_{P'}$ and $p_{1}$ on $P'$, are not endpoints of such chords. The endpoints of crossing chords lie between $l_{Z}$ and $r_{Z}$ on $Z\in\{P_{\rm up},P_{\rm down}\}$.
In $(\Lambda_{0})$ and $(\Lambda_{1})$, the active vertices are $p_{2}$ and at most one vertex of $P$, as in $(\Omega_{1})$; the rooted caterpillar placed before the $p_{2}$-base of $P$ is placed when only $p_{2}$ is active. At the end of $(\Lambda_{1})$, the active vertices are $p_{2}$ and $r_{P}$.
In $(\Lambda_{2})$, by (J2), the neighbor of $p_{2}$ on $Q$ is the last unplaced neighbor of $p_{2}$. So the active vertices are $r_{P}$ and the last placed vertex of $Q$, and, at the end of $(\Lambda_{2})$, they are $r_{P}$ and $r_{Q}$.
In $(\Lambda_{3})$, suppose that the active vertices are the two endpoints $u$ and $d$ of ${\bf L}_{j+1}$, on $P_{\rm up}$ and $P_{\rm down}$. If the endpoint $u'$ of ${\bf L}_{j}$ on $P_{\rm up}$ is not $u$, then every crossing chord with endpoint $u$ belongs to a crossing link ${\bf L}_{k}$ with $k\geq j+1$, because the crossing links are parallel, so its other endpoint is placed; hence, once the vertex of $P_{\rm up}$ that follows $u$ is placed, $u$ is not active, and the active vertices are $d$ and the last placed vertex of $P_{\rm up}$, up to $u'$. In the same way, the vertices of $P_{\rm down}$ up to the endpoint $d'$ of ${\bf L}_{j}$ are placed with $u'$ and the last placed vertex of $P_{\rm down}$ active. The middle vertices of ${\bf L}_{j}$ are placed right after $d'$ (or $u'$), and then the active vertices are $u'$ and $d'$. By (J3), the implants on the vertices placed in $(\Lambda_{2})$ and $(\Lambda_{3})$ are locks, except possibly on the $p_{1}$-base of $P'$ if it is placed there. As the $p_{1}$-base of $P'$ is $l_{P'}$ or lies between $l_{P'}$ and $p_{1}$, this happens only if it is $l_{P'}$, which is an endpoint of ${\bf L}_{1}$; it is then one of the two active vertices from its placement until the end of $(\Lambda_{3})$, and the argument above does not change. This also holds when $P=P'$ and $l_{P}=r_{P}$: then the $p_{1}$-base of $P'$ can be $r_{P}$, which is placed in $(\Lambda_{1})$.
At the end of $(\Lambda_{3})$, the active vertices are $l_{P_{\rm up}}$ and $l_{P_{\rm down}}$.
In $(\Lambda_{4})$, once the vertex that follows $l_{Q'}$ is placed, $l_{Q'}$ is not active (its crossing chords end at placed vertices, and its implant is a lock by (J3), unless it is the $p_{2}$-base of $P$, whose rooted caterpillar is placed before it in $(\Lambda_{1})$). So the active vertices are $l_{P'}$ and the last placed vertex of $Q'$.
In $(\Lambda_{5})$, the neighbor of $p_{1}$ on $Q'$ (or $l_{Q'}$, if it is this neighbor) is no longer active, and the active vertices are $l_{P'}$ and $p_{1}$.
In $(\Lambda_{6})$, the active vertices are $p_{1}$ and the last placed vertex of $P'$, or $p_{1}$ and the $p_{1}$-base of $P'$, as in $(\Omega_{5})$, and the remaining rooted caterpillar of the implant on the $p_{1}$-base of $P'$ is placed when only $p_{1}$ is active besides this base.
\end{proof}

\paragraph{The structures of Subcase I.$\beta$ are bulbs.}
Let $(B,p_{1},p_{2})$ be a structure counted in a case of Subcase I.$\beta$, built as in the figure of the case. As in Subcase I.$\alpha$, $B$ is connected, $p_{1}$ and $p_{2}$ are not cut vertices of $B$, and they belong to a common 2-connected block of $B$, as \autoref{lem:bulb_layout} requires. By construction, the crossing links are pairwise parallel, and every other chord is in the link of a pencil or of a 2-door of the construction, so it has one endpoint at a pole and the other endpoint at an internal vertex of a ${\bf B}$-path; so the assumptions made in the paragraph on the layout with crossing links hold, and it is enough to choose $P$ and $P'$ such that (J1)--(J3) hold. In I.$\beta$.1 and I.$\beta$.2, let $P$ be the ${\bf B}$-path that has a $p_{2}$-pencil or a strong $p_{2}$-door that stays at $p_{2}$, and $P=P_{\rm up}$ if there is none; by the descriptions of these cases, at each pole at most one ${\bf B}$-path has such a pencil or door. Let $P'$ be defined in the same way with $p_{1}$ in place of $p_{2}$. In I.$\beta$.3, the names of the ${\bf B}$-paths are chosen so that $i=1$ in the description of the case, and we let $P=P_{\rm down}$, which has a strong $p_{2}$-door, and $P'=P_{\rm up}$, which has a strong $p_{1}$-door. As in Subcase I.$\alpha$, when a case contains two configurations that differ by the exchange of $p_{1}$ and $p_{2}$, it is enough to treat the one shown in the figure.

The structures of Case~I have no horizontal chord, so (J1) holds.
For (J2), the chords with endpoint $p_{2}$ are the chords of the links of the $p_{2}$-pencils and the chords of the $p_{2}$-lateral links of case~(i). By the choice of $P$ in I.$\beta$.1 and I.$\beta$.2, and by the description of I.$\beta$.3, $Q$ has no $p_{2}$-pencil and its $p_{2}$-lateral link is not of case~(i) (a lateral link of case~(i) gives a strong door that stays at its pole). Hence every chord with endpoint $p_{2}$ has its other endpoint on $P$: it ends at the $p_{2}$-base of $P$, which is in $P[p_{2},r_{P}]$, or it is a chord of a link of the $p_{2}$-pencil of $P$, whose endpoints are in $P[p_{2},r_{P}]$ because, in the structures of the cases, the pencils are parallel to the crossing links. The same holds at $p_{1}$.
For (J3), by the descriptions of the cases, the implants that are not locks are on bases, and the doors of these bases are strong. We check each subcase.
\begin{itemize}
\item[--] I.$\beta$.1: no ${\bf B}$-path has a strong door, so all implants are locks.
\item[--] I.$\beta$.2: only $P_{\rm up}$ has strong doors, and $P_{\rm down}$ is locky. If $P_{\rm up}=P=P'$, the bases of $P_{\rm up}$ are the $p_{2}$-base of $P$ and the $p_{1}$-base of $P'$, and if they coincide (I.$\beta$.2.1.e.ii), the implant on the common base may be a rooted double caterpillar, as (J3) allows. Otherwise, by the choice of $P$ and $P'$, the down-path has a pencil at a pole $p_{i}$, which happens in I.$\beta$.2.2.c and I.$\beta$.2.3.c. In I.$\beta$.2.2.c ($i=2$ in the figures), $P'=P_{\rm up}$, the $p_{1}$-up-door is strong, and a strong $p_{2}$-up-door collides with it, so the implant of the $p_{2}$-up-door is the implant on the $p_{1}$-base of $P'$; it is a rooted caterpillar, as the strong doors of this case are counted by $\genf{D}^{*}$. In I.$\beta$.2.3.c, the strong door of the up-path is at the pole of the up-pencil, where $P_{\rm up}$ is $P$ or $P'$, and the other up-door is not strong.
\item[--] I.$\beta$.3: by the description of the case, with $i=1$, the implants that are not locks are on the $p_{1}$-up-base, which is the $p_{1}$-base of $P'$, and on the $p_{2}$-down-base, which is the $p_{2}$-base of $P$, and they are rooted caterpillars, as all doors are normal. This also holds when the two doors of a ${\bf B}$-path collide, as their common base is then the $p_{1}$-up-base or the $p_{2}$-down-base.
\end{itemize}
In all cases, (J3) holds, and \autoref{lem:bulb_layout} and \autoref{lem:crossing_layout} show that $(B,p_{1},p_{2})$ is an abstract bulb.

\paragraph{The layout of 3-bulbs.}
Let $(B,p_{1},p_{2})$ be a 2-graph with the structure of a 3-bulb described in \autoref{sec:structure_of_bulbs}: ${\bf B}$-paths $P_{\rm up}$ and $P_{\rm down}$, a horizontal link, chords with one endpoint at a pole and the other endpoint on a ${\bf B}$-path, no crossing chord, and implants on the internal vertices of the ${\bf B}$-paths. Let $X\in\{P_{\rm up},P_{\rm down}\}$, and let $Y$ be the other ${\bf B}$-path.
The layout $\Theta(X)$ of $B$ is the concatenation of the following blocks.
\begin{itemize}
\item[$(\Theta_{0})$] The vertex $p_{2}$.
\item[$(\Theta_{1})$] The $p_{2}$-base $b$ of $X$, preceded by one rooted caterpillar of the implant on $b$ placed before $b$ if this implant is not a lock; the internal vertices of the $p_{2}$-lateral link of $X$; then the vertices of $X$ that follow $b$, up to the neighbor of $p_{1}$ on $X$, in the order of $X$ from $p_{2}$ to $p_{1}$.
\item[$(\Theta_{2})$] The vertex $p_{1}$.
\item[$(\Theta_{3})$] The vertices of $Y$ from the neighbor of $p_{2}$ up to the neighbor of $p_{1}$, in the order of $Y$; then the remaining rooted caterpillar of the implant on the $p_{1}$-base of $Y$, placed after it, if this implant is not a lock.
\end{itemize}
As before, the leaves of locks and the middle vertices of chords, including those of the horizontal chords, are placed right after their root and their second endpoint. We use the following conditions.
\begin{itemize}
\item[(G1)] Every chord with endpoint $p_{2}$ that is not a horizontal chord has its other endpoint on $X$, and every chord with endpoint $p_{1}$ that is not a horizontal chord has its other endpoint on $Y$.
\item[(G2)] Every implant is a lock, except possibly the implants on the $p_{2}$-base of $X$ and on the $p_{1}$-base of $Y$, which may be rooted caterpillars.
\end{itemize}

The next lemma is the version of \autoref{lem:two_path_layout} for the layout $\Theta(X)$ of 3-bulbs, under (G1) and (G2).
It is used for the structures of Case~II.

\begin{lemma}\label{lem:three_bulb_layout}
Under (G1) and (G2), at most two vertices are active at each step of $\Theta(X)$.
\end{lemma}

\begin{proof}
In $(\Theta_{0})$ and $(\Theta_{1})$, the active vertices are $p_{2}$ and at most one vertex of $X$, as in $(\Omega_{1})$: by (G1), no vertex of $X$ is the endpoint of a chord with endpoint $p_{1}$, so a vertex of $X$ has no unplaced neighbor once the next vertex of $X$ is placed, and the rooted caterpillar placed before the $p_{2}$-base of $X$ is placed when only $p_{2}$ is active.
In $(\Theta_{2})$, the neighbor of $p_{1}$ on $X$ has no unplaced neighbor left: its implant is a lock by (G2), unless it is the $p_{2}$-base of $X$, whose rooted caterpillar is placed. So the active vertices are $p_{2}$, which is adjacent to the first vertex of $Y$, and $p_{1}$. The middle vertices of the horizontal chords are placed right after $p_{1}$ and are never active.
In $(\Theta_{3})$, by (G1), the neighbor of $p_{2}$ on $Y$ is the last unplaced neighbor of $p_{2}$. So, once it is placed, the active vertices are $p_{1}$ and this vertex, and, as in $(\Omega_{5})$, the active vertices are $p_{1}$ and the last placed vertex of $Y$, or $p_{1}$ and the $p_{1}$-base of $Y$: the vertices of $Y$ are endpoints of chords only with endpoint $p_{1}$, which is placed, and their implants are locks except on the $p_{1}$-base of $Y$. After the last vertex of $Y$, the $p_{1}$-base of $Y$ has no unplaced neighbor outside its implant, and its remaining rooted caterpillar is placed when only $p_{1}$ is active besides it.
\end{proof}

\paragraph{The structures of Case II are bulbs.}
Let $(B,p_{1},p_{2})$ be a structure counted in a case of Case~II, built as in the figure of the case. As before, $B$ is connected, $p_{1}$ and $p_{2}$ are not cut vertices of $B$, and they belong to a common 2-connected block of $B$, as \autoref{lem:bulb_layout} requires. So it is enough to choose $X$ such that (G1) and (G2) hold.
Let $X$ be the ${\bf B}$-path that has a $p_{2}$-pencil or a strong $p_{2}$-door that stays at $p_{2}$. If there is none, let $X$ be a ${\bf B}$-path that has no $p_{1}$-pencil and no strong $p_{1}$-door that stays at $p_{1}$, and $X=P_{\rm down}$ if both ${\bf B}$-paths have this property. Let $Y$ be the other ${\bf B}$-path. By the descriptions of the cases and by the paragraph on the paths and doors of the construction, $X$ is well defined; we use the same two sources for the properties of the structure stated below.
The chords with endpoint $p_{i}$ that are not horizontal chords are the chords of the links of the $p_{i}$-pencils and the chords of the $p_{i}$-lateral links of case~(i), and a lateral link of case~(i) gives a strong door that stays at its pole. The path $Y$ has no $p_{2}$-pencil and no strong $p_{2}$-door that stays at $p_{2}$. No ${\bf B}$-path has, at each of its two poles, a pencil or a strong door that stays at this pole; so $X$ has no $p_{1}$-pencil and no strong $p_{1}$-door that stays at $p_{1}$, both when $X$ is chosen at $p_{2}$ and when it is not. This gives (G1).
Every implant is a rooted caterpillar, and it is a lock unless its root is a base; an implant on a base that is not a lock makes the door of this base strong. A strong door that does not stay at its pole collides with the door at the other pole of its ${\bf B}$-path, so its base is also the base of that door. Hence an implant that is not a lock is on the $p_{2}$-base of $X$, on the $p_{1}$-base of $Y$, on the $p_{1}$-base of $X$ when it is also the $p_{2}$-base of $X$, or on the $p_{2}$-base of $Y$ when it is also the $p_{1}$-base of $Y$. This gives (G2), and \autoref{lem:bulb_layout} and \autoref{lem:three_bulb_layout} show that $(B,p_{1},p_{2})$ is an abstract bulb.

\paragraph{The counted structures belong to their cases.}
Let $(B,p_{1},p_{2})$ be a structure counted in a case, built as in the figure of the case, and let $X_{\rm up}$, $X_{\rm down}$ and $C$ be as in the paragraph on the paths and doors of the construction. By the previous paragraphs, $(B,p_{1},p_{2})$ is an abstract bulb, so the results of \autoref{sec:structure_of_bulbs} apply to it. By the paragraph on the paths and doors of the construction, every chord of $C$ has length at most two, the middle vertex of every chord of length two has degree two in $B$, and the endpoints of a chord of length two are not consecutive on $C$. By \autoref{lem:bpaths_choice}(a), $X_{\rm up}$ and $X_{\rm down}$, with these names, are a choice of the ${\bf B}$-paths of the bulb.

With this choice, the chords, the up and down links, the crossing links, the horizontal link, the zones and the implants of the bulb are those of the construction. The lateral links, the bases, the pencils and the doors of the bulb are those of the structure, described in the paragraph on the paths and doors of the construction. So a ${\bf B}$-path (in Case~II, of length at least three) has a strong door if and only if it has a strong door of the construction, and every strong door that stays at its pole is a door of the construction. In Case~II, no condition of a case concerns the doors of a ${\bf B}$-path of length two. In I.$\alpha$.3.3 and I.$\beta$.3, the names of the paths of the construction give $i=1$ in the description of the case: the $p_{1}$-up-door and the $p_{2}$-down-door are strong doors of the construction, there is no $p_{2}$-up-pencil and no $p_{1}$-down-pencil, the $p_{2}$-up-lateral link and the $p_{1}$-down-lateral link are of case~(ii) or case~(iii), and the implants that are not locks are on the $p_{1}$-up-base and on the $p_{2}$-down-base. So the conditions of the cases on the horizontal link, the crossing links, the implants, the empty ${\bf B}$-paths, the lengths of the ${\bf B}$-paths, the pencils, the number of ${\bf B}$-paths with a strong door, the doors of the construction, whether the bulb is up-collisional or down-collisional, and the collisions between pencils, crossing links and doors of the construction hold by the construction. The other conditions concern the $p_{2}$-up-door in the figures of I.$\beta$.2.1.a and I.$\beta$.2.1.b, where exactly one up-door is strong, and of I.$\beta$.2.2.a.i.x, I.$\beta$.2.2.a.ii.x, I.$\beta$.2.2.b.i.x and I.$\beta$.2.2.b.ii.x, where the $p_{2}$-up-door is not strong and its base is or is not an endpoint of the rightmost crossing link. In these cases, the $p_{2}$-up-lateral link is an edge or a path of length two, and the implant on the $p_{2}$-up-base is a lock, so the $p_{2}$-up-door is not strong. Indeed, by the paragraph on the paths and doors of the construction, it is enough that the $p_{2}$-up-base is not the base of the strong door of the construction, or that the implant on this base is a lock: in I.$\beta$.2.1.a and I.$\beta$.2.1.b.ii, an endpoint of a crossing link lies on $P_{\rm up}$ between the base of the strong door and $p_{2}$, by the factor $y\genf{S}_{1}$ and by $\genf{F}_{1}$; in I.$\beta$.2.1.b.iii, the subpath of $P_{\rm up}$ from this base to $p_{2}$ is counted by $y\genf{S}_{2}y+y\genf{H}_{1}y$, so it is neither an edge nor a path of length two whose middle vertex has degree two in $B$; in I.$\beta$.2.1.b.i, the implant on this base is a lock; and in I.$\beta$.2.2.a and I.$\beta$.2.2.b, the pencil lies between the bases of the two up-doors. In I.$\beta$.2.2.a and I.$\beta$.2.2.b, the factors $y^{2}\genf{H}_{1}+y^{2}\genf{S}_{2}$ and $y+xy^{2}$ give the position of the $p_{2}$-up-base. Hence the bulb satisfies the conditions of the case in which the structure is counted (see also \autoref{sec:computer_checks}), and the structure is a decomposition of the bulb that the description of the case counts.

\section{Connected graphs with bulbs}\label{sec:graphs_with_bulbs}

In this section we give the generating function of the connected graphs with at least one bulb, for labeled graphs (\autoref{sec:exact_labelled}) and for unlabeled graphs (\autoref{sec:exact_unlabelled}).

\subsection{Labeled case}\label{sec:exact_labelled}

Recall that $\Ccal$ is the class of connected graphs with pathwidth at most two, that $\Ccal^{(k)}$ is the class of graphs in $\Ccal$ with $k$ bulbs, and that $\Dcal=\bigcup_{k\geq1}\Ccal^{(k)}$ (\autoref{sec:decomposing_graphs}). Also recall the class $\dot{\Scal}$ of abstract stems (\autoref{sec:stems_poles_bulbs}) and the classes $\ddot{\Ccal}^{(k)}$ and $\ddot{\Dcal}$ of 2-graphs (\autoref{sec:decomposing_graphs}).

For $\mathcal{X} \in \{ \dot{\mathcal{S}}, \mathcal{G}, \mathcal{C}, \mathcal{C}^{(k)}, \mathcal{D}, \ddot{\mathcal{C}}^{(k)}, \ddot{\mathcal{D}} \}$, recall the sets $\mathcal{X}_n$ (\autoref{sec:graphs_without_bulbs}); we denote the exponential generating function of $\mathcal{X}$ by the same letter in sans-serif font, for instance $\dot{\mathsf{S}}(x)$, $\mathsf{C}^{(k)}(x)$, $\ddot{\mathsf{D}}(x)$. For $\dot{\Scal}$, $\ddot{\Ccal}^{(k)}$ and $\ddot{\Dcal}$, the roots are labeled. In this subsection we do not count edges: $\mathsf{W}(x)$ is the series $\mathsf{W}$ of \autoref{tab:labelled_basic_gf} at $y=1$. By \autoref{th:bulb_classification}, the generating function $\mathsf{B}(x)$ of abstract bulbs in \autoref{lem:gf_equalities} is $\mathsf{B}(x,1)$, where $\mathsf{B}(x,y)$ is the generating function of bulbs obtained in \autoref{sec:exact_counting}.
The next lemma gives the exponential generating functions of $\dot{\Scal}$, $\ddot{\Ccal}^{(k)}$, $\ddot{\Dcal}$, $\Ccal^{(k)}$ for $k\geq1$, and $\Dcal$.
For $\Ccal^{(k)}$ and $\Dcal$, the proof uses \autoref{th:structure}; the series of ends is not known, and the lemma bounds it by the series of stems and of extremal attachments.

\begin{lemma}
	\label{lem:gf_equalities}
	Let $\mathsf{E}(x)$ be the generating function of abstract ends, and $\mathsf{E}^{\circ}(x)$ that of the abstract ends whose graph is not a caterpillar (the root of an end is labeled, as for stems). Let $\mathsf{A}(x)$ be the generating function of abstract extremal attachments (whose root is not labeled). Let $\mathsf{B}(x)=\mathsf{B}^{\circ}(x)+\mathsf{B}^{\bullet}(x)$ be the generating function of abstract bulbs (whose poles are not labeled), where $\mathsf{B}^{\circ}(x)=1$ counts the trivial bulb and $\mathsf{B}^{\bullet}(x)$ the non-trivial abstract bulbs. The following equalities hold.
	\begin{align}
		\dot{\mathsf{S}}(x) &= \mathsf{W}(x),\label{eq:gf_stems} \\
		\ddot{\mathsf{C}}^{(k)}(x) &= \mathsf{W}(x)^{k+1}\mathsf{B}(x)^k,\quad k\geq 1, \label{eq:gf_ddot_ck}\\
		\ddot{\mathsf{D}}(x) &= \frac{\mathsf{W}(x)^2\mathsf{B}(x)}{1-\mathsf{W}(x)\mathsf{B}(x)}, \label{eq:gf_ddot_d}\\
		{\mathsf{C}}^{(1)}(x) &= \frac{1}{2}\left(\mathsf{E}(x)^{2}\mathsf{B}^{\bullet}(x)+\mathsf{E}^{\circ}(x)^{2}\mathsf{B}^{\circ}(x)\right), \label{eq:gf_c1}\\
		{\mathsf{C}}^{(k)}(x) &= \frac{1}{2}\left(\mathsf{E}(x)\mathsf{B}^{\bullet}(x)+\mathsf{E}^{\circ}(x)\mathsf{B}^{\circ}(x)\right)^{2}\mathsf{W}(x)^{k-1}\mathsf{B}(x)^{k-2},\quad k\geq 2, \label{eq:gf_ck}\\
		{\mathsf{D}}(x) &= {\mathsf{C}}^{(1)}(x)+\frac{1}{2}\cdot\frac{\left(\mathsf{E}(x)\mathsf{B}^{\bullet}(x)+\mathsf{E}^{\circ}(x)\mathsf{B}^{\circ}(x)\right)^{2}\mathsf{W}(x)}{1-\mathsf{W}(x)\mathsf{B}(x)}. \label{eq:gf_d}
	\end{align}
	Also, $\mathsf{E}^{\circ}(x)\leq\mathsf{E}(x)\leq\mathsf{W}(x)\mathsf{A}(x)$ coefficientwise.
\end{lemma}

\begin{proof}
	These relations follow from the symbolic method. The class $\dot{\Scal}$ is the class of abstract stems, and its generating function is $\mathsf{W}(x)$ (\autoref{tab:labelled_basic_gf}); this gives \eqref{eq:gf_stems}.

	By definition, every choice of abstract bulbs $(B_{i},p_{i},p_{i+1})$, $i\in[k]$, and abstract stems $(T_{i},p_{i})$, $i\in[k+1]$, that satisfies the two conditions in the definition of $\ddot{\Ccal}^{(k)}$ gives an element $(G,p_{1},p_{k+1})$ of $\ddot{\Ccal}^{(k)}$; the poles get their labels from the stems. We show that $(G,p_{1},p_{k+1})$ determines $k$ and the two sequences.
	Consider the bipartite graph whose vertices are the graphs $B_{1},\ldots,B_{k},T_{1},\ldots,T_{k+1}$ and the poles $p_{1},\ldots,p_{k+1}$, where a pole is adjacent to the graphs that contain it. This bipartite graph is a tree: the path $p_{1}B_{1}p_{2}\cdots B_{k}p_{k+1}$ with a leaf $T_{i}$ at each $p_{i}$. As any two of the graphs meet only in a pole, every cycle of $G$ lies in one of them, every block of one of them is a block of $G$, and, for $2\leq i\leq k$, the vertex $p_{i}$ separates $p_{1}$ from $p_{k+1}$ in $G$.
	For $i\in[k]$, let $\overline{B}_{i}$ be the block of $(B_{i},p_{i},p_{i+1})$. Let $P$ be a path of $G$ from $p_{1}$ to $p_{k+1}$. Then $P$ meets $p_{2},\ldots,p_{k}$ in this order, and its subpath from $p_{i}$ to $p_{i+1}$ lies in $B_{i}$. By definition, $(B_{i},p_{i},p_{i+1})$ is the $(p_{i},p_{i+1})$-extension of $\overline{B}_{i}$ in some graph $H\in\Dcal$, so every vertex of $B_{i}$ that is not in $\overline{B}_{i}$ belongs to a connected graph ${F}_{H}(\overline{B}_{i},z)\subseteq B_{i}$, with $z\in V(\overline{B}_{i})\setminus\{p_{i},p_{i+1}\}$, that meets $\overline{B}_{i}$ only in $z$. A path between $p_{i}$ and $p_{i+1}$ that enters this graph must leave it through $z$ again, so the subpath of $P$ from $p_{i}$ to $p_{i+1}$ lies in $\overline{B}_{i}$. Hence the blocks of $G$ that contain an edge of $P$ are $\overline{B}_{1},\ldots,\overline{B}_{k}$, in this order along $P$. These blocks do not depend on the choice of the two sequences, and they determine $k$ and the vertices $p_{2},\ldots,p_{k}$: $p_{i+1}$ is the common vertex of $\overline{B}_{i}$ and $\overline{B}_{i+1}$. Then, for $i\in[k]$, $(B_{i},p_{i},p_{i+1})$ is the $(p_{i},p_{i+1})$-extension of $\overline{B}_{i}$ in $G$. Indeed, in $G$ and in $H$, the graph $B_{i}$ meets the rest of the graph only in $p_{i}$ and $p_{i+1}$ (for $H$, see \autoref{sec:decomposing_graphs}). So, for $z\in V(\overline{B}_{i})\setminus\{p_{i},p_{i+1}\}$, the members of $\Ccal_{G}(z)$ and the members of $\Ccal_{H}(z)$ that contain neither $p_{i}$ nor $p_{i+1}$ are the same graphs, all contained in $B_{i}$. As $p_{i},p_{i+1}\in V(\overline{B}_{i})$, this gives ${F}_{G}(\overline{B}_{i},z)={F}_{H}(\overline{B}_{i},z)$.
	For $i\in[k+1]$, $T_{i}$ is the union of the members of $\Ccal_{G}(p_{i})$ that contain no vertex of $\overline{B}_{j}-p_{i}$ for $j\in\{i-1,i\}\cap[k]$ (the graph with the single vertex $p_{i}$ if there is none). Indeed, the members of $\Ccal_{G}(p_{i})$ are the members of $\Ccal_{T_{i}}(p_{i})$ and, for each $j\in\{i-1,i\}\cap[k]$, the member that contains $B_{j}-p_{i}$, which is connected (see \autoref{sec:decomposing_graphs}). This gives \eqref{eq:gf_ddot_ck}.
	As $k$ is determined by $(G,p_{1},p_{k+1})$, the classes $\ddot{\Ccal}^{(k)}$, $k\geq1$, are pairwise disjoint, and \eqref{eq:gf_ddot_d} is the sum of \eqref{eq:gf_ddot_ck} over $k\geq1$.

	Concerning $\mathcal{C}^{(k)}$ and $\mathcal{D}$, by \autoref{th:structure}, the union of the graphs of a sequence $(E_{1},B_{1},T_{2},B_{2},\ldots,\allowbreak T_{k},B_{k},E_{k+1})$ of pieces as in \autoref{lem:gluing} is a graph of $\mathcal{C}^{(k)}$, and each graph of $\mathcal{C}^{(k)}$ is obtained from exactly two such sequences, one the reverse of the other: $E_{1}$ and $E_{k+1}$ are abstract ends, and an end next to the trivial bulb is not a caterpillar. The poles get their labels from the ends and from the stems. For $k=1$, this gives $\mathsf{E}^{2}\mathsf{B}^{\bullet}+(\mathsf{E}^{\circ})^{2}\mathsf{B}^{\circ}$. For $k\geq 2$, the first and the last bulb, with their ends, give the factor $(\mathsf{E}\mathsf{B}^{\bullet}+\mathsf{E}^{\circ}\mathsf{B}^{\circ})^{2}$, and the other $k-2$ bulbs and the $k-1$ stems give $\mathsf{B}^{k-2}\mathsf{W}^{k-1}$. We divide by $2$ because of the reversal (the two sequences are different, because their first ends have roots with different labels), and the sum over $k\geq 1$ gives $\mathsf{D}(x)$.
	Finally, an end determines the stem and the extremal attachment at its root, and it is the union of the two (see the definition of ends in \autoref{sec:decomposing_graphs}), which gives $\mathsf{E}(x)\leq\mathsf{W}(x)\mathsf{A}(x)$. The inequality $\mathsf{E}^{\circ}(x)\leq\mathsf{E}(x)$ holds because $\mathsf{E}^{\circ}$ counts a subclass of the abstract ends.
\end{proof}

Every graph of $\Ccal$ belongs to $\Ccal^{(k)}$ for exactly one $k\geq0$, so $\Ccal$ is the disjoint union of $\Ccal^{(0)}$ and $\Dcal$, and
\begin{equation}\label{eq:connected_split_exact}
\mathsf{C}(x)=\mathsf{D}(x)+\mathsf{C}^{(0)}(x).
\end{equation}

\subsection{Unlabeled case}\label{sec:exact_unlabelled}

In this subsection and in \autoref{sec:unlabelled_asymptotic_enumeration}, graphs, 1-graphs and 2-graphs are counted up to isomorphism, where an isomorphism of 1-graphs or of 2-graphs maps the roots to the roots, in the same order. For a class $\Xcal$, the set $\Xcal_{n}$ is the set of isomorphism classes of elements of $\Xcal$ with $n$ vertices (\autoref{sec:graphs_without_bulbs}), and we denote by $\mathsf{X}_{u}(x)=\sum_{n\geq0}|\Xcal_{n}|\,x^{n}$ its ordinary generating function, for instance $\mathsf{C}_{u}(x)$, $\mathsf{C}^{(k)}_{u}(x)$, $\mathsf{D}_{u}(x)$ and $\mathsf{G}_{u}(x)$. In the same way, $\mathsf{W}_{u}(x)$, $\mathsf{B}_{u}(x)$, $\mathsf{A}_{u}(x)$, $\mathsf{E}_{u}(x)$ and $\mathsf{E}^{\circ}_{u}(x)$ count the isomorphism classes of abstract stems, of abstract bulbs, of abstract extremal attachments, of abstract ends, and of abstract ends whose graph is not a caterpillar. As in \autoref{lem:gf_equalities}, the root of a stem and the root of an end are counted, and the poles of a bulb and the root of an extremal attachment are not. We write $\mathsf{B}^{\bullet}_{u}(x)=\mathsf{B}_{u}(x)-1$ for the non-trivial bulbs. The series of \autoref{tab:unlabelled_basic_gf} replace the series of \autoref{tab:labelled_basic_gf} with the same name, and the other series of \autoref{tab:labelled_basic_gf} are computed with them (see the caption of \autoref{tab:unlabelled_basic_gf}). Except in \autoref{lem:unlabelled_bulbs}, all generating functions are taken at $y=1$.

We use the following fact several times: if an involution acts on a finite set with $a$ elements, $b$ of which are fixed, then it has $\frac{1}{2}(a+b)$ orbits, because every orbit has one or two elements.

The next lemma gives the generating function of the isomorphism classes of abstract bulbs.
The cases of \autoref{sec:exact_counting} give it with the unlabeled series, except for the eight cases whose labeled generating function contains a factor $\frac{1}{2}$ for the exchange of the names of the ${\bf B}$-paths; in these cases, the fact on involutions changes the generating function.

\begin{lemma}\label{lem:unlabelled_bulbs}
Let $\mathsf{B}_{u}(x,y)$ be the ordinary generating function of the isomorphism classes of abstract bulbs, where $x$ marks the non-pole vertices and $y$ marks the edges. Then $\mathsf{B}_{u}(x,y)$ is the sum of $y$ (the trivial bulb) and of the generating functions of the cases of \autoref{sec:exact_counting}, computed with the series of \autoref{tab:unlabelled_basic_gf}, with $\mathsf{set}_{\geq k}(xy^{2})$ replaced by $(xy^{2})^{k}/(1-xy^{2})$, and with the following generating functions for the eight cases whose labeled generating function contains a factor $\frac{1}{2}$ for the exchange of the names of the ${\bf B}$-paths. Here $\genf{U}(x^{2},y^{2})$ denotes the series $\genf{U}$ with $x^{2}$ and $y^{2}$ in place of $x$ and $y$, and $\genf{V}=(y+xy^{2})^{2}\genf{R}_{2}$ and $\genf{V}'=(2xy^{3}+x^{2}y^{4})\genf{R}_{2}$.
\begin{itemize}
\item I.$\alpha$.1: $y^{3}\genf{S}_{1}+\frac{1}{2}\bigl((y^{2}\genf{S}_{1})^{2}+y^{4}\genf{S}_{1}(x^{2},y^{2})\bigr)$.
\item I.$\alpha$.3.3: $(\genf{D}^{*}\genf{S})^{2}-\frac{1}{2}\bigl(\genf{V}^{2}-\genf{V}(x^{2},y^{2})\bigr)$.
\item I.$\beta$.1.1: $\frac{1}{2}\bigl((y\genf{S}_{1}\genf{S})^{2}\genf{L}\genf{F}+y^{2}(\genf{S}_{1}\genf{S})(x^{2},y^{2})\,\genf{L}\cdot\seq\bigl((\genf{S}\genf{H})(x^{2},y^{2})\,\genf{L}\bigr)\bigr)$.
\item I.$\beta$.3.1.c: $\genf{S}_{1}y\genf{D}^{*}\genf{L}\genf{F}\genf{S}\bigl(\genf{L}^{*}(1+y\genf{R}_{1})+y\genf{R}_{1}y+y\genf{R}_{1}xy^{2}\bigr)-\frac{1}{2}\bigl(\genf{V}^{2}-\genf{V}(x^{2},y^{2})\bigr)\genf{L}$.
\item II.$\alpha$.3: $\dfrac{y}{1-xy^{2}}\cdot\frac{1}{2}\bigl((y\genf{R}_{1}y)^{2}+y^{4}\genf{R}_{1}(x^{2},y^{2})\bigr)$.
\item II.$\alpha$.6: $\dfrac{xy^{2}}{1-xy^{2}}\cdot\frac{1}{2}\bigl((y\genf{R}_{1}y)^{2}+y^{4}\genf{R}_{1}(x^{2},y^{2})\bigr)$.
\item II.$\gamma$.1.1: $\frac{1}{2}\genf{L}\bigl((\genf{S}_{2}y^{2})^{2}+y^{4}\genf{S}_{2}(x^{2},y^{2})\bigr)$.
\item II.$\gamma$.1.3: $\genf{L}\bigl(\genf{D}^{*}_{1}\genf{S}\genf{H}y+\genf{D}^{*}_{2}\genf{S}\bigr)^{2}-\frac{1}{2}\genf{L}\bigl(\genf{V}'^{2}-\genf{V}'(x^{2},y^{2})\bigr)$.
\end{itemize}
\end{lemma}

\begin{proof}
In \autoref{sec:exact_counting}, the objects of a bulb $(B,p_{1},p_{2})$ (doors, pencils, links, zones, sequences of locks, implants) are defined from the 2-graph and from its ${\bf B}$-paths with their names, and two choices of the ${\bf B}$-paths whose names correspond under the automorphism of \autoref{lem:bpaths_choice}(b) give the same objects (\autoref{sec:bulb_classification}). So an isomorphism between two bulbs of the same case that preserves the names of the ${\bf B}$-paths maps the objects of one bulb onto the corresponding objects of the other. Conversely, isomorphisms between the corresponding objects that agree at their common vertices form an isomorphism between the bulbs. Hence, in a case where the description of the case determines the names of the ${\bf B}$-paths, the isomorphism classes of bulbs correspond to the tuples of isomorphism classes of objects, and the generating function of the case is obtained from the generating functions of the objects by the same sums and products as in the labeled case. By \autoref{sec:basic_objects_gf}, the series of \autoref{tab:unlabelled_basic_gf}, and the other series of \autoref{tab:labelled_basic_gf} computed with them, count the isomorphism classes of the objects. In Case~II, the $(p_{1},p_{2})$-paths of length two whose middle vertex has degree two in $B$ are isomorphic to each other, so the sets of at least $k$ of these paths, counted up to isomorphism, have generating function $(xy^{2})^{k}/(1-xy^{2})$. In II.$\alpha$.1, II.$\alpha$.2, II.$\alpha$.4 and II.$\alpha$.5, a bulb also fits the description of the case with both choices of the names of the ${\bf B}$-paths, but the description does not use these names: up to isomorphism, the bulb is determined by the number of these paths and, in II.$\alpha$.2 and II.$\alpha$.5, by the implant on the vertex of $\{b_{\rm up},b_{\rm down}\}$ that has degree more than two in $B$. In the same way, in I.$\alpha$.1 when the poles are adjacent, one ${\bf B}$-path is the edge $p_{1}p_{2}$, and the sequence of locks on the other one determines the bulb. So the generating functions of these cases need no other change.

In I.$\alpha$.1 when the poles are not adjacent, and in I.$\beta$.1.1, II.$\alpha$.3, II.$\alpha$.6 and II.$\gamma$.1.1, the two ${\bf B}$-paths play the same role, and the product of the generating functions of the objects, without the factor $\frac{1}{2}$, counts the pairs formed by a bulb of the case and a choice of the up-path, up to isomorphisms that preserve the names. Exchanging the names is an involution on this set of pairs, and its orbits correspond to the isomorphism classes of bulbs. A pair is fixed if and only if an isomorphism of the 2-graph $(B,p_{1},p_{2})$ to itself exchanges the two ${\bf B}$-paths. Then the parts of $B$ on the two ${\bf B}$-paths are isomorphic, which gives $\genf{U}(x^{2},y^{2})$ in place of $\genf{U}^{2}$, and the parts of $B$ that meet both ${\bf B}$-paths are fixed by the exchange. A link and a multiset of paths of length two between the poles are always fixed. In a zone, the exchange maps an up triangle to a down triangle and a square to a square, so a zone is fixed if and only if it consists of squares whose two sides are isomorphic; these zones have generating function $\seq\bigl((\genf{S}\genf{H})(x^{2},y^{2})\genf{L}\bigr)$. By the fact on involutions, the generating function of the case is half the sum of the number of pairs and of the number of fixed pairs, which gives the formulas above.

In I.$\alpha$.3.3, I.$\beta$.3.1.c and II.$\gamma$.1.3, the product of \autoref{sec:exact_counting} counts a bulb twice when it fits the description of the case with both choices of the names of the ${\bf B}$-paths; in these bulbs, both ${\bf B}$-paths have generating function $\genf{V}$ (in II.$\gamma$.1.3, $\genf{V}'$). In the unlabeled case, the product counts such a bulb twice if its two ${\bf B}$-paths are not isomorphic, and once if they are isomorphic, because then the two choices give the same tuple of isomorphism classes. The bulbs of the first kind have generating function $\frac{1}{2}\bigl(\genf{V}^{2}-\genf{V}(x^{2},y^{2})\bigr)$, multiplied by $\genf{L}$ for the crossing link in I.$\beta$.3.1.c and for the horizontal link in II.$\gamma$.1.3 (with $\genf{V}'$ in place of $\genf{V}$ in II.$\gamma$.1.3), and we subtract it.
\end{proof}

We write $\mathsf{B}_{u}(x)=\mathsf{B}_{u}(x,1)$.
The next lemma is the unlabeled version of \autoref{lem:gf_equalities} for $\Dcal$.
The sequences of pieces that are equal to their reverse give the additional term $\mathsf{D}^{\mathrm{pal}}_{u}(x)$.

\begin{lemma}\label{lem:unlabelled_gf_equalities}
Let $\mathsf{B}^{\mathrm{sym}}_{u}(x)$ be the generating function of the isomorphism classes of the abstract bulbs $(B,p_{1},p_{2})$ that are isomorphic to $(B,p_{2},p_{1})$, and let $\mathsf{B}^{\mathrm{sym},\bullet}_{u}(x)=\mathsf{B}^{\mathrm{sym}}_{u}(x)-1$. Then
\[
\mathsf{D}_{u}(x)=\frac{1}{2}\Bigl(\mathsf{E}_{u}(x)^{2}\mathsf{B}^{\bullet}_{u}(x)+\mathsf{E}^{\circ}_{u}(x)^{2}+\frac{\mathsf{N}_{u}(x)}{1-\mathsf{W}_{u}(x)\mathsf{B}_{u}(x)}+\mathsf{D}^{\mathrm{pal}}_{u}(x)\Bigr),
\]
where $\mathsf{N}_{u}(x)=\bigl(\mathsf{E}_{u}(x)\mathsf{B}^{\bullet}_{u}(x)+\mathsf{E}^{\circ}_{u}(x)\bigr)^{2}\mathsf{W}_{u}(x)$ (unlike the series $\mathsf{N}(x)$ in the proof of \autoref{lem:connected_with_bulbs}, the series $\mathsf{N}_{u}(x)$ does not contain the factor $\frac{1}{2}$) and
\[
\mathsf{D}^{\mathrm{pal}}_{u}(x)=\mathsf{E}_{u}(x^{2})\mathsf{B}^{\mathrm{sym},\bullet}_{u}(x)+\mathsf{E}^{\circ}_{u}(x^{2})+\bigl(\mathsf{E}_{u}\mathsf{B}^{\bullet}_{u}+\mathsf{E}^{\circ}_{u}\bigr)(x^{2})\cdot\frac{\mathsf{W}_{u}(x)+\mathsf{W}_{u}(x^{2})\mathsf{B}^{\mathrm{sym}}_{u}(x)}{1-\mathsf{W}_{u}(x^{2})\mathsf{B}_{u}(x^{2})}.
\]
\end{lemma}

\begin{proof}
An isomorphism between two graphs of $\Ccal^{(k)}$ maps a sequence of pieces as in \autoref{lem:gluing} whose union is the first graph to such a sequence whose union is the second graph; by \autoref{th:structure}(ii), it maps the bulbs, the stems at the internal poles and the ends of one graph to those of the other, in the same order or in the reverse order. Conversely, isomorphisms between the pieces that agree at the poles form an isomorphism between the graphs. So the isomorphism classes of graphs of $\Ccal^{(k)}$ are the orbits of the reversal acting on the sequences of isomorphism classes of pieces. By the fact on involutions, $|\Ccal^{(k)}_{n}|$ is half the sum of the number of these sequences with $n$ vertices and of the number of those that are equal to their reverse.

As in the proof of \autoref{lem:gf_equalities}, the sequences have generating function $\mathsf{E}_{u}^{2}\mathsf{B}^{\bullet}_{u}+(\mathsf{E}^{\circ}_{u})^{2}$ for $k=1$ and $(\mathsf{E}_{u}\mathsf{B}^{\bullet}_{u}+\mathsf{E}^{\circ}_{u})^{2}\mathsf{W}_{u}^{k-1}\mathsf{B}_{u}^{k-2}$ for $k\geq2$ (we omit the argument $x$). A sequence that is equal to its reverse is determined by its first half and by its middle piece. Its middle piece is a stem if $k$ is even, and a bulb that is isomorphic to itself with its poles exchanged if $k$ is odd; these bulbs are counted by $\mathsf{B}^{\mathrm{sym}}_{u}(x)$. Summing over $k\geq1$, we get the expression of $\mathsf{D}_{u}(x)$ in the statement.
\end{proof}

\section{Asymptotic enumeration}\label{sec:asymptotic_enumeration}

In this section we prove \autoref{th:labelled_asymptotics} and \autoref{th:unlabelled_asymptotics}. We use the methods of \cite{Fl08}, which derive asymptotic estimates from local expansions of generating functions; \autoref{sec:singularity_analysis} recalls the two results that we need. By \eqref{eq:connected_split_exact}, the generating function $\mathsf{C}(x)$ of the connected graphs of pathwidth at most two is the sum of the generating function $\mathsf{D}(x)$ of the graphs with at least one bulb and the generating function $\mathsf{C}^{(0)}(x)$ of the graphs without bulbs. We know the generating function of the graphs with at least one bulb as an expression in the series of ends (\autoref{lem:gf_equalities}, and \autoref{lem:unlabelled_gf_equalities} for unlabeled graphs), and its dominant singularity depends only on the generating functions of stems and of bulbs, which we know exactly. We only bound the number of graphs without bulbs (\autoref{lem:bound_c0}), and this bound shows that they are negligible. \autoref{sec:exact_labelled_edges} deals with labeled graphs, and \autoref{sec:unlabelled_asymptotic_enumeration} with unlabeled graphs.

\subsection{Singularity analysis}\label{sec:singularity_analysis}

Our main reference is \cite[Part~B, Chapter~IV]{Fl08}.
Let $\mathsf{U}(x)=\sum_{n\geq 0}u_{n}x^{n}$ be a power series with non-negative coefficients and with radius of convergence $\rho_U$, where $0<\rho_U<\infty$.
For a labeled class $\mathcal{U}$ with exponential generating function $\mathsf{U}(x)$ we have $|\mathcal{U}_{n}|=n!\,u_{n}$; for an unlabeled class with ordinary generating function $\mathsf{U}(x)$ we have $|\mathcal{U}_{n}|=u_{n}$.
By Pringsheim's Theorem \cite[Theorem~IV.6]{Fl08}, $x=\rho_U$ is a singularity of $\mathsf{U}(x)$.
The singularities of $\mathsf{U}(x)$ on the circle $|x|=\rho_U$ are its \emph{dominant singularities}.
The radius $\rho_U$ gives the exponential growth of the coefficients, as $\limsup_{n\to\infty}u_{n}^{1/n}=1/\rho_U$, and the type of the dominant singularities gives the subexponential factor.
We use two results of this kind.

The first one is the case of a single simple pole in \cite[Theorem~IV.10]{Fl08}.

\begin{proposition}[{\cite[Theorem~IV.10]{Fl08}}]\label{prop:simple_pole}
Assume that $\mathsf{U}(x)$ is meromorphic in a disc $|x|<R$ with $R>\rho_U$, and that its only singularity on the circle $|x|=\rho_U$ is a simple pole at $x=\rho_U$. Then
\[
u_{n}=-\frac{\operatorname{Res}(\mathsf{U}(x),\rho_U)}{\rho_U}\cdot\rho_U^{-n}\cdot(1+o(1)).
\]
\end{proposition}

The constant in \autoref{prop:simple_pole} is positive. Indeed, $\mathsf{U}(x)>0$ for $0<x<\rho_U$, and $\mathsf{U}(x)$ has a simple pole at $\rho_U$, so $\operatorname{Res}(\mathsf{U}(x),\rho_U)=\lim_{x\to\rho_U^{-}}(x-\rho_U)\mathsf{U}(x)\leq0$, and this residue is not zero, because $\rho_U$ is a pole; hence it is negative.
Let $c=-\operatorname{Res}(\mathsf{U}(x),\rho_U)/\rho_U$. Then $\mathsf{U}(x)-c/(1-x/\rho_U)$ is analytic at $x=\rho_U$, and $u_{n}\sim c\,\rho_U^{-n}$.

The second result is about the exponential of a function with a simple pole.
A class of graphs $\Gcal$ is \emph{decomposable} if a graph $G$ is in $\Gcal$ if and only if every connected component of $G$ is in $\Gcal$.
The class of graphs of pathwidth at most two is decomposable, because the pathwidth of a graph is the maximum of the pathwidths of its connected components.
If $\Gcal$ is a decomposable class of labeled graphs and $\Ccal$ is the class of connected graphs in $\Gcal$, then $\Gcal=\genf{set}(\Ccal)$, so $\mathsf{G}(x)=\exp(\mathsf{C}(x))$ \cite[Part~A]{Fl08}.

\begin{proposition}[{\cite[Section~8]{BM-Weller14}}, {\cite[Proposition~23]{BM-Weller14arXiv}}]\label{prop:set_of_simple_pole}
Let $\mathsf{C}(x)$ be a power series such that
\[
\mathsf{C}(x)=\frac{\alpha}{1-x/\rho}+\mathsf{K}(x),
\]
where $\alpha>0$, $\rho>0$, and $\mathsf{K}(x)$ is a power series with radius of convergence larger than $\rho$. Let $\beta=\mathsf{K}(\rho)$ and $\mathsf{G}(x)=\exp(\mathsf{C}(x))$. Then
\[
[x^{n}]\mathsf{C}(x)\sim\alpha\,\rho^{-n}
\qquad\text{and}\qquad
[x^{n}]\mathsf{G}(x)\sim\frac{\alpha^{1/4}e^{\alpha/2+\beta}}{2\sqrt{\pi}\,n^{3/4}}\cdot e^{2\sqrt{\alpha n}}\cdot\rho^{-n}.
\]
\end{proposition}

In \autoref{prop:set_of_simple_pole}, $\alpha=-\operatorname{Res}(\mathsf{C}(x),\rho)/\rho$, that is, $\alpha$ is the constant $c$ of \autoref{prop:simple_pole} for $\mathsf{U}=\mathsf{C}$.
In the labeled case, $\mathsf{G}(x)$ and $\mathsf{C}(x)$ are exponential generating functions, and the estimates of \autoref{prop:set_of_simple_pole} are multiplied by $n!$.
In the unlabeled case (\autoref{sec:unlabelled_asymptotic_enumeration}), $\mathsf{G}(x)=\exp\bigl(\sum_{k\geq 1}\mathsf{C}(x^{k})/k\bigr)$; if $\rho<1$, the series $\sum_{k\geq 2}\mathsf{C}(x^{k})/k$ has radius of convergence at least $\rho^{1/2}>\rho$, so \autoref{prop:set_of_simple_pole} applies to $\sum_{k\geq 1}\mathsf{C}(x^{k})/k$, with $\beta=\mathsf{K}(\rho)+\sum_{k\geq 2}\mathsf{C}(\rho^{k})/k$.

\subsection{Asymptotic enumeration for the labeled case}\label{sec:exact_labelled_edges}

In this subsection we prove \autoref{th:labelled_asymptotics}. We use the two results of singularity analysis recalled in \autoref{sec:singularity_analysis}: \autoref{prop:simple_pole}, on a power series with a simple pole, and \autoref{prop:set_of_simple_pole}, on its exponential. As in \autoref{sec:exact_labelled}, all generating functions are exponential generating functions in the variable $x$, with $y=1$. A power series is \emph{non-negative} if all its coefficients are non-negative. If $\mathsf{U}(x)$ is non-negative and converges at a real number $r>0$, then $|\mathsf{U}(x)|\leq\mathsf{U}(|x|)$ for $|x|\leq r$, and $[x^{n}]\mathsf{U}(x)\leq\mathsf{U}(r)\,r^{-n}$ for every $n\geq0$. We use these two facts several times.

Let $\xi\approx0.567143$ be the positive root of $xe^{x}=1$, and let $\rho_{B}\approx0.192568$ be the smallest positive zero of the function
\begin{equation}\label{eq:rho_B}
h(x)=2x^{2}e^{3x}-4xe^{2x}+1.
\end{equation}
We have $h(0)=1$ and, as $e^{\xi}=1/\xi$, $h(\xi/2)=\sqrt{\xi}/2-1<0$. Hence $\rho_{B}<\xi/2\approx0.283572$.

The next lemma gives the analytic properties of the generating functions in the labeled case: the radii of convergence of $\mathsf{W}(x)$ and $\mathsf{B}(x)$, the convergence of the series of ends in the disc $|x|<\rho_{B}$, and the zero $\rho_{D}$ of $1-\mathsf{W}(x)\mathsf{B}(x)$.

\begin{lemma}\label{lem:labelled_singularities}
\begin{enumerate}[label=(\roman*)]
\item $\mathsf{W}(x)$ is analytic in the disc $|x|<\xi/2$.
\item $\mathsf{B}(x)$ is analytic in the disc $|x|<\rho_{B}$, and $\mathsf{B}(x)\to+\infty$ when $x\to\rho_{B}$ with $0<x<\rho_{B}$.
\item $\mathsf{A}(x)$, $\mathsf{E}(x)$, $\mathsf{E}^{\circ}(x)$, $\mathsf{C}^{(1)}(x)$ and $\mathsf{C}^{(2)}(x)$ are analytic in the disc $|x|<\rho_{B}$.
\item There is exactly one real number $\rho_{D}\in(0,\rho_{B})$ such that $\mathsf{W}(\rho_{D})\mathsf{B}(\rho_{D})=1$. In the closed disc $|x|\leq\rho_{D}$, the function $1-\mathsf{W}(x)\mathsf{B}(x)$ vanishes only at $x=\rho_{D}$, and $\rho_{D}$ is a simple zero of this function.
\end{enumerate}
\end{lemma}

\begin{proof}
(i) At $y=1$, \autoref{tab:labelled_basic_gf} gives $\genf{H}=xe^{x}$,
\[
\genf{J}(x)=xe^{x}+\frac{x^{2}(e^{x}-1)^{2}}{2(1-xe^{x})}-\frac{x^{2}}{2},\qquad
\genf{T}(x)=x\bigl(\genf{J}(2x)-\genf{J}(x)\bigr),\qquad
\mathsf{W}(x)=x\exp\bigl(\genf{J}(2x)-\genf{J}(x)\bigr).
\]
For $|x|<\xi$, we have $|xe^{x}|\leq|x|e^{|x|}<\xi e^{\xi}=1$. So $\genf{J}(x)$ is analytic in $|x|<\xi$, $\genf{J}(2x)$ is analytic in $|x|<\xi/2$, and so is $\mathsf{W}(x)$.

(ii) By \autoref{sec:exact_counting}, $\mathsf{B}(x)$ is the sum of $1$ (the trivial bulb) and of the generating functions of the cases. Each of them is obtained by sums, differences and products from polynomials in $x$ and $y$, from the generating functions of \autoref{tab:labelled_basic_gf}, from $\seq_{\geq1}(\genf{S}\genf{L}\genf{H})$ and, in Case~II, from the series $\genf{set}_{\geq k}(xy^{2})$. At $y=1$, the functions $\genf{H}=xe^{x}$, $\genf{L}=2e^{x}-1$ and $\genf{set}_{\geq k}(x)$ are entire, and the other functions have only the following denominators: $1-xe^{x}$; $1-\genf{H}-\genf{L}\genf{H}=1-2xe^{2x}$, in $\genf{P}$; $1-\genf{S}\genf{L}\genf{H}$, in $\seq_{\geq1}(\genf{S}\genf{L}\genf{H})$ and in $\genf{F}_{1}$; and $1-\square-\triangledown-\triangleup$, in $\genf{F}$, $\genf{F}_{1}$ and $\genf{F}^{+}$. The four series
\[
xe^{x},\qquad 2xe^{2x},\qquad \genf{S}\genf{L}\genf{H}=\frac{xe^{x}(2e^{x}-1)}{1-xe^{x}},\qquad \square+\triangledown+\triangleup
\]
are non-negative, and they take the value $1$ at $\xi$, at $\xi/2$, at $\xi/2$ and at $\rho_{B}$, respectively, and at no smaller positive number. For $\genf{S}\genf{L}\genf{H}$, this holds because $\genf{S}\genf{L}\genf{H}=1$ if and only if $2xe^{2x}=1$. For the last series, it holds because $\triangledown=\triangleup=\genf{S}\genf{L}\genf{H}$, $\genf{S}\genf{H}+1=1/(1-xe^{x})$ and $\genf{L}+1=2e^{x}$, so that
\[
1-\square-\triangledown-\triangleup=1-\genf{L}\bigl((\genf{S}\genf{H}+1)^{2}-1\bigr)=\frac{h(x)}{(1-xe^{x})^{2}}.
\]
As $\rho_{B}<\xi/2<\xi$, none of the four denominators vanishes in the disc $|x|<\rho_{B}$, and $\mathsf{B}(x)$ is analytic there. Every case counts a set of bulbs, so its generating function is non-negative, and $\mathsf{B}(x)$ is at least, coefficientwise, the generating function $\frac{1}{2}\genf{S}_{1}^{2}\genf{L}\genf{F}\genf{S}^{2}$ of the case I.$\beta$.1.1. For $0<x<\rho_{B}$, this gives $\mathsf{B}(x)\geq\frac{1}{2}\genf{S}_{1}^{2}\genf{L}\genf{F}\genf{S}^{2}$, and the right-hand side tends to $+\infty$ when $x\to\rho_{B}$, because $\genf{F}=(1-xe^{x})^{2}/h(x)$.

(iii) Recall the injective map defined after \autoref{lem:factorization_point}: it sends a non-trivial extremal attachment $(A,p)$ of a graph of $\Dcal$ to a pair formed by an abstract bulb $(B,p,t)$ and the $t$-stem of the graph, where $A$ is the union of $B$ and of the graph of the $t$-stem, and these two graphs meet only in $t$ (see the proof of \autoref{lem:boundary_property}). The root $p$ of the attachment is a pole of the bulb and is not labeled, and the vertex $t$ is the other pole of the bulb, which is not labeled, and the root of the stem, which is labeled. Hence $\mathsf{A}(x)\leq1+\mathsf{B}(x)\mathsf{W}(x)$ coefficientwise, where $1$ counts the trivial extremal attachment. By \autoref{lem:gf_equalities}, $\mathsf{E}^{\circ}(x)\leq\mathsf{E}(x)\leq\mathsf{W}(x)\mathsf{A}(x)$ coefficientwise. By (i) and (ii), the non-negative series $\mathsf{B}(x)\mathsf{W}(x)$ converges for $|x|<\rho_{B}$, and so do $\mathsf{A}(x)$, $\mathsf{E}(x)$ and $\mathsf{E}^{\circ}(x)$. The claim for $\mathsf{C}^{(1)}(x)$ and $\mathsf{C}^{(2)}(x)$ follows from \eqref{eq:gf_c1} and \eqref{eq:gf_ck}, as $\mathsf{B}^{\bullet}(x)=\mathsf{B}(x)-1$.

(iv) The series $\mathsf{W}(x)\mathsf{B}(x)$ is non-negative, its constant term is $0$, and its coefficients of $x$ and $x^{2}$ are $1$ and $2$: the stem with one vertex and the trivial bulb give $x$, and the stem with one edge and the trivial bulb, and the stem with one vertex and the triangle, give $x^{2}$. So the function $t\mapsto\mathsf{W}(t)\mathsf{B}(t)$ is continuous and increasing on $[0,\rho_{B})$, with a positive derivative on $(0,\rho_{B})$; its value at $t=0$ is $0$, and, by (ii) and $\mathsf{W}(t)\geq t$, it tends to $+\infty$ when $t\to\rho_{B}$. This gives exactly one $\rho_{D}\in(0,\rho_{B})$ with $\mathsf{W}(\rho_{D})\mathsf{B}(\rho_{D})=1$, and $\rho_{D}$ is a simple zero of $1-\mathsf{W}(x)\mathsf{B}(x)$.
Now let $|x|\leq\rho_{D}$. Then $|\mathsf{W}(x)\mathsf{B}(x)|\leq\mathsf{W}(|x|)\mathsf{B}(|x|)\leq1$. If $|\mathsf{W}(x)\mathsf{B}(x)|=1$, then $|x|=\rho_{D}$ and all the terms of the series $\mathsf{W}(x)\mathsf{B}(x)$ with a non-zero coefficient have the same argument. In particular, $x$ and $x^{2}$ have the same argument, so $x$ is a positive real number, and $x=\rho_{D}$.
\end{proof}

The next lemma gives the asymptotic number of labeled abstract bulbs.
It follows from a simple pole of $\mathsf{B}(x)$ at $\rho_{B}$, which comes from the zones.

\begin{lemma}\label{lem:bulbs_labelled_asymptotics}
The number of abstract bulbs whose non-pole vertices are labeled with $[n]$ (the poles are not labeled) is asymptotically $c_{B}\,\rho_{B}^{-n}\,n!$, where $c_{B}=-\operatorname{Res}(\mathsf{B}(x),\rho_{B})/\rho_{B}>0$.
\end{lemma}

\begin{proof}
This number is $n!\,[x^{n}]\mathsf{B}(x)$. By the proof of \autoref{lem:labelled_singularities}(ii), in the disc $|x|<\xi/2$ the denominators of the generating functions of the cases can vanish only at the zeros of $h(x)$. So $\mathsf{B}(x)$ is meromorphic in this disc. The series $\square+\triangledown+\triangleup$ is non-negative and its coefficients of $x$ and $x^{2}$ are positive, so, as in the proof of \autoref{lem:labelled_singularities}(iv), it takes the value $1$ on the circle $|x|=\rho_{B}$ only at $x=\rho_{B}$. The series $\genf{F}$, $\genf{F}_{1}$ and $\genf{F}^{+}$ count zones, and every case counts at most one zone: a zone is a dissection of the cycle $P_{\rm up}\cup P_{\rm down}$ (\autoref{sec:basic_objects_gf}), and the cases of Case~II have no zone. So the generating function of every case is a polynomial of degree at most one in $\genf{F}$, $\genf{F}_{1}$ and $\genf{F}^{+}$, whose coefficients are analytic in $|x|<\xi/2$. As $\genf{F}_{1}=\seq(\triangledown)(\square+\triangleup)\genf{F}$ and $\genf{F}^{+}=\genf{F}-1$, we get $\mathsf{B}(x)=\mathsf{U}_{0}(x)+\mathsf{U}_{1}(x)\genf{F}(x)$, where $\mathsf{U}_{0}(x)$ and $\mathsf{U}_{1}(x)$ are analytic in $|x|<\xi/2$. As $\genf{F}=(1-xe^{x})^{2}/h(x)$ and $\rho_{B}$ is a simple zero of $h(x)$ ($h'(\rho_{B})\approx-6.3745$), the function $\mathsf{B}(x)$ has at most a simple pole at $\rho_{B}$, and it has a pole there by \autoref{lem:labelled_singularities}(ii). The claim follows from \autoref{prop:simple_pole} and the remark after it.
\end{proof}

The next lemma gives the asymptotic number of connected graphs with at least one bulb.
The simple pole of $\mathsf{D}(x)$ at $\rho_{D}$ comes from the factor $1/(1-\mathsf{W}(x)\mathsf{B}(x))$.

\begin{lemma}\label{lem:connected_with_bulbs}
The function $\mathsf{D}(x)$ is meromorphic in the disc $|x|<\rho_{B}$, and its only singularity in the closed disc $|x|\leq\rho_{D}$ is a simple pole at $\rho_{D}$. So the radius of convergence of $\mathsf{D}(x)$ is $\rho_{D}$, and
\[
|\Dcal_{n}|\sim c\,\rho_{D}^{-n}\,n!,\qquad\text{where }c=-\frac{\operatorname{Res}(\mathsf{D}(x),\rho_{D})}{\rho_{D}}>0.
\]
\end{lemma}

\begin{proof}
By \eqref{eq:gf_d},
\[
\mathsf{D}(x)=\mathsf{C}^{(1)}(x)+\frac{\mathsf{N}(x)}{1-\mathsf{W}(x)\mathsf{B}(x)},\qquad\text{where }\mathsf{N}(x)=\frac{1}{2}\bigl(\mathsf{E}(x)\mathsf{B}^{\bullet}(x)+\mathsf{E}^{\circ}(x)\mathsf{B}^{\circ}(x)\bigr)^{2}\mathsf{W}(x).
\]
By \autoref{lem:labelled_singularities}, $\mathsf{C}^{(1)}(x)$ and $\mathsf{N}(x)$ are analytic in $|x|<\rho_{B}$, so $\mathsf{D}(x)$ is meromorphic in this disc, and its only singularity in the closed disc $|x|\leq\rho_{D}$ is $\rho_{D}$. As $\mathsf{N}(x)$ is non-negative and non-zero, $\mathsf{N}(\rho_{D})>0$. As $\rho_{D}$ is a simple zero of $1-\mathsf{W}(x)\mathsf{B}(x)$, it is a simple pole of $\mathsf{D}(x)$, with residue $-\mathsf{N}(\rho_{D})/(\mathsf{W}\mathsf{B})'(\rho_{D})<0$. In particular, the radius of convergence of $\mathsf{D}(x)$ is $\rho_{D}$. The estimate follows from \autoref{prop:simple_pole}, as $|\Dcal_{n}|=n!\,[x^{n}]\mathsf{D}(x)$.
\end{proof}

The next lemma shows that the connected graphs without bulbs are negligible.
Its proof uses the bound of \autoref{lem:bound_c0}.

\begin{lemma}\label{lem:graphs_without_bulbs_negligible}
The series $\mathsf{C}^{(0)}(x)$ is analytic in the disc $|x|<\rho_{B}$. For every $r$ with $\rho_{D}<r<\rho_{B}$, we have $|\Ccal^{(0)}_{n}|=O\bigl(n^{6}(\rho_{D}/r)^{n}\bigr)\,|\Dcal_{n}|$; in particular, $|\Ccal^{(0)}_{n}|=o(|\Dcal_{n}|)$.
\end{lemma}

\begin{proof}
Let $\rho_{D}<r<\rho_{B}$. By \autoref{lem:labelled_singularities}, the non-negative series $\mathsf{W}(x)$, $\mathsf{C}^{(1)}(x)$ and $\mathsf{C}^{(2)}(x)$ converge at $r$, so their coefficients of $x^{n}$ are at most $M\,r^{-n}$, for some constant $M$. By \autoref{lem:bound_c0}, \eqref{eq:gf_stems}, and as $|\Xcal_{n}|=n!\,[x^{n}]\mathsf{X}(x)$ for each class $\Xcal$, for $n\geq2$,
\[
|\Ccal^{(0)}_{n}|\leq|\dot{\Scal}_{n}|+|\Ccal^{(1)}_{n+6}|+|\Ccal^{(2)}_{n+6}|\leq n!\,M\,r^{-n}+2\,(n+6)!\,M\,r^{-n-6}=O\bigl(n^{6}\,r^{-n}\bigr)\,n!.
\]
So $[x^{n}]\mathsf{C}^{(0)}(x)=|\Ccal^{(0)}_{n}|/n!=O(n^{6}r^{-n})$ for every $r<\rho_{B}$, which shows that $\mathsf{C}^{(0)}(x)$ is analytic in $|x|<\rho_{B}$. With \autoref{lem:connected_with_bulbs}, this gives the estimate.
\end{proof}

\paragraph{Proof of \autoref{th:labelled_asymptotics}.}
By \eqref{eq:connected_split_exact}, $|\Ccal_{n}|=|\Dcal_{n}|+|\Ccal^{(0)}_{n}|$. By \autoref{lem:connected_with_bulbs} and \autoref{lem:graphs_without_bulbs_negligible},
\[
|\Ccal_{n}|\sim c\,\gamma^{n}\,n!,\qquad\text{where }\gamma=1/\rho_{D}.
\]
By \autoref{lem:labelled_singularities}(iv), $\rho_{D}$ is the smallest positive root of $\mathsf{W}(x)\mathsf{B}(x)=1$, that is, of
\[
x\,e^{\genf{J}(2x)-\genf{J}(x)}=\frac{1}{\mathsf{B}(x)}.
\]
This equation has the form $xe^{f(x,e^{x})}=g(x,e^{x})$, where $f(x,e^{x})=\genf{J}(2x)-\genf{J}(x)$ and $g(x,e^{x})=1/\mathsf{B}(x)$ are rational functions in $x$ and $e^{x}$, by the proof of \autoref{lem:labelled_singularities} and by \autoref{th:bulb_classification}. So the number $\rho$ of \autoref{th:labelled_asymptotics} is $\rho_{D}$.

For the second part, the class $\Gcal$ of graphs of pathwidth at most two is decomposable, so $\mathsf{G}(x)=\exp(\mathsf{C}(x))$ (see \autoref{sec:singularity_analysis}). By \eqref{eq:connected_split_exact}, \autoref{lem:connected_with_bulbs} and \autoref{lem:graphs_without_bulbs_negligible}, the function $\mathsf{C}(x)=\mathsf{D}(x)+\mathsf{C}^{(0)}(x)$ is meromorphic in the disc $|x|<\rho_{B}$, and its only singularity in the closed disc $|x|\leq\rho_{D}$ is a simple pole at $\rho_{D}$, with residue $-c\,\rho_{D}$. As the poles of $\mathsf{C}(x)$ in $|x|<\rho_{B}$ are isolated, we can write
\[
\mathsf{C}(x)=\frac{c}{1-x/\rho_{D}}+\mathsf{K}(x),
\]
where $\mathsf{K}(x)$ is a power series with radius of convergence larger than $\rho_{D}$. By \autoref{prop:set_of_simple_pole}, with $\alpha=c$, $\rho=\rho_{D}$ and $\beta=\mathsf{K}(\rho_{D})$,
\[
[x^{n}]\mathsf{G}(x)\sim\frac{c^{1/4}e^{c/2+\beta}}{2\sqrt{\pi}\,n^{3/4}}\,e^{2\sqrt{cn}}\,\rho_{D}^{-n}.
\]
As $|\Gcal_{n}|=n!\,[x^{n}]\mathsf{G}(x)$, this is \eqref{eq:all_labelled_asymptotics}, with $a=c^{1/4}e^{c/2+\beta}/(2\sqrt{\pi})$ and $b=2\sqrt{c}$.
\qed

\paragraph{The series $\mathsf{B}(x)$.}
Adding the term $1$ of the trivial bulb and the generating functions of the cases of \autoref{sec:exact_counting}, at $y=1$, we obtain
\[
\mathsf{B}(x)=\frac{\sum_{k=0}^{10}p_{k}(x)\,e^{kx}}{8\,(1-xe^{x})^{2}\,(1-2xe^{2x})\,h(x)},
\]
where $h(x)$ is the function \eqref{eq:rho_B} and
\begin{align*}
p_{10}&=64x^{7}+256x^{8}+384x^{9}+256x^{10}+64x^{11}\\
p_{9}&=-128x^{6}-592x^{7}-1216x^{8}-1312x^{9}-704x^{10}-144x^{11}\\
p_{8}&=224x^{6}+832x^{7}+1632x^{8}+1536x^{9}+640x^{10}+96x^{11}\\
p_{7}&=72x^{6}+272x^{7}-272x^{8}-480x^{9}-184x^{10}-16x^{11}\\
p_{6}&=-112x^{4}-96x^{5}-448x^{6}-1184x^{7}-928x^{8}-280x^{9}-16x^{10}\\
p_{5}&=-368x^{3}+896x^{4}+240x^{5}+152x^{6}+720x^{7}+608x^{8}+176x^{9}+8x^{10}\\
p_{4}&=288x^{2}+232x^{3}-956x^{4}-160x^{5}+120x^{6}-60x^{8}-24x^{9}\\
p_{3}&=-256x^{2}-244x^{3}+432x^{4}+40x^{5}-128x^{6}-96x^{7}-24x^{8}\\
p_{2}&=-128x+260x^{2}+24x^{3}+4x^{4}+8x^{5}+24x^{6}+16x^{7}+4x^{8}\\
p_{1}&=16+56x-48x^{2}-28x^{3}-16x^{4}\\
p_{0}&=-8.
\end{align*}
The three factors of the denominator come from the sequences of locks ($1-xe^{x}$), from the pencils and the series $\seq_{\geq1}(\genf{S}\genf{L}\genf{H})$ ($1-2xe^{2x}$), and from the zones ($h(x)$); see the proof of \autoref{lem:labelled_singularities}. \autoref{sec:closed_forms} explains how this expression was computed.

\paragraph{Numerical values.}
This expression of $\mathsf{B}(x)$ can be evaluated numerically with any precision. Its coefficients agree with the numbers of labeled bulbs computed by brute force for at most eight non-pole vertices ($n![x^{n}]\mathsf{B}(x)=1,1,11,197,4690,135487,4559792,174760861,7522394922$ for $n=0,\ldots,8$). This expression gives $c_{B}\approx0.378740$ and $1/\rho_{B}\approx5.192967$; with the expression of $\mathsf{W}(x)$ in the proof of \autoref{lem:labelled_singularities}, it gives $\rho_{D}\approx0.175908$ and $\gamma=1/\rho_{D}\approx5.684787$. \autoref{sec:computer_checks} describes how the numbers of bulbs and these values were computed. \autoref{tab:singularities_labelled} collects the radii of convergence of the generating functions used in this subsection. The constants $c$ and $b$ of \autoref{th:labelled_asymptotics} depend on $\mathsf{E}(x)$ and $\mathsf{E}^{\circ}(x)$, which we know only through the bounds used in \autoref{lem:labelled_singularities}(iii). The constant $a$ depends, through $\beta=\mathsf{K}(\rho_{D})$, also on $\mathsf{C}^{(0)}(x)$, which we know only through the bound of \autoref{lem:bound_c0}. For these reasons, we do not compute these constants.

\begin{table}[htb]
\renewcommand{\arraystretch}{1.2}
\begin{center}
\begin{tabular}{||c|c||}
\hline
\textbf{Generating function} & \textbf{Radius of convergence}\\
\hline
$\mathsf{W}(x)$ & $\xi/2\approx0.283572$\\
$\mathsf{B}(x)$, $\mathsf{B}^{\bullet}(x)$ & $\rho_{B}\approx0.192568$ (simple pole)\\
$\mathsf{A}(x)$, $\mathsf{E}(x)$, $\mathsf{E}^{\circ}(x)$ & $\geq\rho_{B}$\\
$\mathsf{C}^{(0)}(x)$, $\mathsf{C}^{(1)}(x)$, $\mathsf{C}^{(2)}(x)$ & $\geq\rho_{B}$\\
$\mathsf{D}(x)$, $\mathsf{C}(x)$ & $\rho_{D}\approx0.175908$ (simple pole)\\
\hline
\end{tabular}
\end{center}
\caption{The radii of convergence of the generating functions of \autoref{sec:exact_labelled_edges}. The radius of $\mathsf{W}(x)$ is $\xi/2$, because $\genf{J}(2x)\to+\infty$ when $x\to\xi/2$ from below; the value $\rho_{B}$ is given by \autoref{lem:labelled_singularities} and \autoref{lem:bulbs_labelled_asymptotics}, the value $\rho_{D}$ by \autoref{lem:labelled_singularities}(iv) and \autoref{lem:connected_with_bulbs}, and the bound for $\mathsf{C}^{(0)}(x)$ by \autoref{lem:graphs_without_bulbs_negligible}.}
\label{tab:singularities_labelled}
\end{table}

\subsection{Asymptotic enumeration for the unlabeled case}\label{sec:unlabelled_asymptotic_enumeration}

In this subsection we prove \autoref{th:unlabelled_asymptotics}. We follow the structure of \autoref{sec:exact_labelled_edges}. We use the conventions and the generating functions of \autoref{sec:exact_unlabelled}.
The next lemma is the unlabeled version of \autoref{lem:labelled_singularities}.

\begin{lemma}\label{lem:unlabelled_singularities}
\begin{enumerate}[label=(\roman*)]
\item $\mathsf{W}_{u}(x)$ is analytic in the disc $|x|<2-\sqrt{3}$, and $\mathsf{W}_{u}(x)\to+\infty$ when $x\to2-\sqrt{3}$ from below.
\item Let $\rho_{B_{u}}\approx0.186781$ be the smallest positive zero of the polynomial $h_{u}(x)=1-7x+9x^{2}-x^{3}$. The function $\mathsf{B}_{u}(x)$ is meromorphic in the disc $|x|<2-\sqrt{3}$, its only pole in this disc is a simple pole at $\rho_{B_{u}}$, and $\mathsf{B}_{u}(x)\to+\infty$ when $x\to\rho_{B_{u}}$ from below.
\item The series $\mathsf{A}_{u}(x)$, $\mathsf{E}_{u}(x)$, $\mathsf{E}^{\circ}_{u}(x)$, $\mathsf{C}^{(1)}_{u}(x)$ and $\mathsf{C}^{(2)}_{u}(x)$ converge in the disc $|x|<\rho_{B_{u}}$.
\item There is exactly one real number $\rho_{D_{u}}\in(0,\rho_{B_{u}})$ such that $\mathsf{W}_{u}(\rho_{D_{u}})\mathsf{B}_{u}(\rho_{D_{u}})=1$. In the closed disc $|x|\leq\rho_{D_{u}}$, the function $1-\mathsf{W}_{u}(x)\mathsf{B}_{u}(x)$ vanishes only at $x=\rho_{D_{u}}$, and $\rho_{D_{u}}$ is a simple zero of this function.
\end{enumerate}
\end{lemma}

\begin{proof}
(i) By \autoref{tab:unlabelled_basic_gf}, the series $\mathsf{W}_{u}(x)$ counts the isomorphism classes of abstract stems, and, at $y=1$, $\genf{H}=x/(1-x)$, $\genf{H}^{\circ}=2x/(1-x)^{2}$,
\[
\genf{J}(x)=\genf{H}+\frac{(\genf{H}-x)^{2}}{2(1-\genf{H})}+\frac{1}{2}(1+\genf{H})\genf{A}(x^{2}),\qquad
\genf{J}^{\circ}(x)=\genf{H}^{\circ}-x^{2}+\frac{(\genf{H}^{\circ}-2x)^{2}}{2(1-\genf{H}^{\circ})}+\frac{1}{2}(1+\genf{H}^{\circ})\genf{A}^{\circ}(x^{2}),
\]
where $\genf{A}=(\genf{H}-x)/(1-\genf{H})$ and $\genf{A}^{\circ}=(\genf{H}^{\circ}-2x)/(1-\genf{H}^{\circ})$, and
\[
\mathsf{W}_{u}(x)=x\exp\Bigl(\sum_{i\geq1}\frac{1}{i}\,\genf{Q}(x^{i})\Bigr),\qquad\text{where }\genf{Q}(x)=\genf{J}^{\circ}(x)-\genf{J}(x)=\genf{T}(x)/x.
\]
We have $1-\genf{H}=(1-2x)/(1-x)$ and $1-\genf{H}^{\circ}=(1-4x+x^{2})/(1-x)^{2}$, whose smallest positive zeros are $1/2$ and $2-\sqrt{3}\approx0.267949$. So $\genf{J}(x)$ and $\genf{J}^{\circ}(x)$ are analytic in $|x|<2-\sqrt{3}$ (the series $\genf{A}(x^{2})$ and $\genf{A}^{\circ}(x^{2})$ are analytic for $|x|^{2}<2-\sqrt{3}$), and so is $\genf{Q}(x)$. The series $\genf{Q}(x)$ counts apex caterpillars, so it is non-negative, and its constant term is $0$. Let $0<r<2-\sqrt{3}$. For $|x|\leq r$ and $i\geq1$, we have $|\genf{Q}(x^{i})|\leq\genf{Q}(r^{i})\leq r^{i-1}\genf{Q}(r)$, so the sum over $i$ converges uniformly in $|x|\leq r$, and $\mathsf{W}_{u}(x)$ is analytic in $|x|<2-\sqrt{3}$. When $x\to2-\sqrt{3}$ from below, $\genf{H}^{\circ}\to1$ and $\genf{H}^{\circ}-2x\to2\sqrt{3}-3>0$, so $\genf{J}^{\circ}(x)\to+\infty$, while $\genf{J}(x)$ stays bounded and the terms with $i\geq2$ are non-negative. Hence $\mathsf{W}_{u}(x)\to+\infty$.

(ii) By \autoref{lem:unlabelled_bulbs}, $\mathsf{B}_{u}(x)$ is the sum of $1$ and of the generating functions of the cases. Each of them is obtained by sums, differences and products from polynomials in $x$, from the series of \autoref{tab:unlabelled_basic_gf} and \autoref{tab:labelled_basic_gf}, from $\seq_{\geq1}(\genf{S}\genf{L}\genf{H})$, from $1/(1-x)$, and, in the eight cases of \autoref{lem:unlabelled_bulbs}, from series $\genf{U}(x^{2})$, where $\genf{U}$ is built from $\genf{H}$, $\genf{S}$, $\genf{S}_{1}$, $\genf{S}_{2}$, $\genf{R}_{1}$ and $\genf{R}_{2}$, and from $\seq\bigl((\genf{S}\genf{H})(x^{2})\genf{L}\bigr)$. At $y=1$,
\[
\genf{H}=\frac{x}{1-x},\qquad \genf{L}=\frac{1+x}{1-x},\qquad \genf{S}=\frac{1-x}{1-2x},\qquad \genf{S}\genf{H}=\frac{x}{1-2x},
\]
\[
\triangledown=\triangleup=\genf{S}\genf{L}\genf{H}=\frac{x(1+x)}{(1-x)(1-2x)},\qquad \square=(\genf{S}\genf{H})^{2}\genf{L},
\]
so all these series are rational functions of $x$. Their only denominators are: $1-x$; $1-\genf{H}=(1-2x)/(1-x)$; $1-\genf{H}-\genf{L}\genf{H}=(1-4x+x^{2})/(1-x)^{2}$, in $\genf{P}$; $1-\genf{S}\genf{L}\genf{H}=(1-4x+x^{2})/((1-x)(1-2x))$, in $\seq_{\geq1}(\genf{S}\genf{L}\genf{H})$ and in $\genf{F}_{1}$;
\[
1-\square-\triangledown-\triangleup=\frac{h_{u}(x)}{(1-x)(1-2x)^{2}},
\]
in $\genf{F}$, $\genf{F}_{1}$ and $\genf{F}^{+}$; $1-2x^{2}$, in $\genf{Z}^{*}$, which contains $\genf{R}_{1}(x^{2})$; and $1-(\genf{S}\genf{H})(x^{2})\genf{L}=(1-x-3x^{2}+x^{3})/((1-x)(1-2x^{2}))$, in I.$\beta$.1.1. The only denominators of $\genf{H}$, $\genf{S}$, $\genf{S}_{1}$, $\genf{S}_{2}$, $\genf{R}_{1}$ and $\genf{R}_{2}$ are $1-x$ and $1-2x$, so the series $\genf{U}(x^{2})$ are analytic for $|x|<1/\sqrt{2}$. The zeros of $h_{u}(x)$ are real: $\rho_{B_{u}}\approx0.186781$, $0.656363$ and $8.156856$. The zeros of $1-4x+x^{2}$ are $2\pm\sqrt{3}$, the zeros of $1-2x^{2}$ are $\pm1/\sqrt{2}$, and the zeros of $1-x-3x^{2}+x^{3}$ have absolute values $0.460811$, $0.675131$ and $3.214320$. So $\mathsf{B}_{u}(x)$ is meromorphic in $|x|<2-\sqrt{3}$, and its only possible pole in this disc is $\rho_{B_{u}}$. As in the proof of \autoref{lem:bulbs_labelled_asymptotics}, the generating function of every case is a polynomial of degree at most one in $\genf{F}$, $\genf{F}_{1}$ and $\genf{F}^{+}$, and this also holds for the eight cases of \autoref{lem:unlabelled_bulbs}. As $h_{u}'(\rho_{B_{u}})\approx-3.7426\neq0$, the pole at $\rho_{B_{u}}$ is at most simple. Every case counts a set of bulbs, so its generating function is non-negative, and $\mathsf{B}_{u}(x)$ is at least, coefficientwise, the term $\frac{1}{2}(\genf{S}_{1}\genf{S})^{2}\genf{L}\genf{F}$ of the case I.$\beta$.1.1. For $0<x<\rho_{B_{u}}$, this gives $\mathsf{B}_{u}(x)\geq\frac{1}{2}(\genf{S}_{1}\genf{S})^{2}\genf{L}\genf{F}$, and the right-hand side tends to $+\infty$ when $x\to\rho_{B_{u}}$, because $\genf{F}=(1-x)(1-2x)^{2}/h_{u}(x)$. So $\rho_{B_{u}}$ is a simple pole.

(iii) Recall the injective map defined after \autoref{lem:factorization_point}: it sends a non-trivial extremal attachment $(A,p)$ of a graph of $\Dcal$ to a pair formed by an abstract bulb $(B,p,t)$ and the $t$-stem of the graph, where $A$ is the union of $B$ and of the graph of the $t$-stem, and these two graphs meet only in $t$ (see the proof of \autoref{lem:boundary_property}). If the bulbs and the stems of two extremal attachments are isomorphic, then the two isomorphisms agree at $t$, and together they form an isomorphism between the attachments. So, if we fix one attachment in each isomorphism class, the map induces an injective map on isomorphism classes, and $\mathsf{A}_{u}(x)\leq1+\mathsf{B}_{u}(x)\mathsf{W}_{u}(x)$ coefficientwise. In the same way, an end is the union of its stem and of its extremal attachment, which meet only in the root, so $\mathsf{E}_{u}(x)\leq\mathsf{W}_{u}(x)\mathsf{A}_{u}(x)$, and $\mathsf{E}^{\circ}_{u}(x)\leq\mathsf{E}_{u}(x)$. By \autoref{th:structure}, every graph of $\Ccal^{(k)}$ is the union of the graphs of a sequence of pieces as in \autoref{lem:gluing}, so $\mathsf{C}^{(1)}_{u}(x)\leq\mathsf{E}_{u}(x)^{2}\mathsf{B}^{\bullet}_{u}(x)+\mathsf{E}^{\circ}_{u}(x)^{2}$ and $\mathsf{C}^{(2)}_{u}(x)\leq\bigl(\mathsf{E}_{u}(x)\mathsf{B}^{\bullet}_{u}(x)+\mathsf{E}^{\circ}_{u}(x)\bigr)^{2}\mathsf{W}_{u}(x)$ coefficientwise. By (i) and (ii), all these series converge for $|x|<\rho_{B_{u}}$.

(iv) The proof is the same as the proof of \autoref{lem:labelled_singularities}(iv). The series $\mathsf{W}_{u}(x)\mathsf{B}_{u}(x)$ is non-negative, its constant term is $0$, and its coefficients of $x$ and $x^{2}$ are $1$ and $2$: the stem with one vertex and the trivial bulb give $x$, and the stem with one edge and the trivial bulb, and the stem with one vertex and the triangle, give $x^{2}$. By (i), (ii) and $\mathsf{W}_{u}(t)\geq t$, the function $t\mapsto\mathsf{W}_{u}(t)\mathsf{B}_{u}(t)$ increases from $0$ to $+\infty$ on $[0,\rho_{B_{u}})$, with a positive derivative on $(0,\rho_{B_{u}})$, and the positive coefficients of $x$ and $x^{2}$ show that $|\mathsf{W}_{u}(x)\mathsf{B}_{u}(x)|<1$ for $|x|\leq\rho_{D_{u}}$, $x\neq\rho_{D_{u}}$.
\end{proof}

The next lemma gives the asymptotic number of unlabeled abstract bulbs.
As in the labeled case, it follows from a simple pole of $\mathsf{B}_{u}(x)$, at $\rho_{B_{u}}$.

\begin{lemma}\label{lem:bulbs_unlabelled_asymptotics}
The number of isomorphism classes of abstract bulbs with $n$ non-pole vertices is asymptotically $c_{B_{u}}\,\rho_{B_{u}}^{-n}$, where $c_{B_{u}}=-\operatorname{Res}(\mathsf{B}_{u}(x),\rho_{B_{u}})/\rho_{B_{u}}>0$.
\end{lemma}

\begin{proof}
This number is $[x^{n}]\mathsf{B}_{u}(x)$. By \autoref{lem:unlabelled_singularities}(ii), $\mathsf{B}_{u}(x)$ is meromorphic in the disc $|x|<2-\sqrt{3}$, and its only singularity in this disc is a simple pole at $\rho_{B_{u}}$. The claim follows from \autoref{prop:simple_pole} and the remark after it.
\end{proof}

The next lemma gives the asymptotic number of unlabeled connected graphs with at least one bulb.
The additional term $\mathsf{D}^{\mathrm{pal}}_{u}(x)$ of \autoref{lem:unlabelled_gf_equalities} is analytic in the disc $|x|<\rho_{B_{u}}$, so it does not change the dominant singularity.

\begin{lemma}\label{lem:unlabelled_connected_with_bulbs}
The series $\mathsf{D}^{\mathrm{pal}}_{u}(x)$ is analytic in the disc $|x|<\rho_{B_{u}}$, the function $\mathsf{D}_{u}(x)$ is meromorphic in this disc, and its only singularity in the closed disc $|x|\leq\rho_{D_{u}}$ is a simple pole at $\rho_{D_{u}}$. So the radius of convergence of $\mathsf{D}_{u}(x)$ is $\rho_{D_{u}}$, and
\[
|\Dcal_{n}|\sim c_{u}\,\rho_{D_{u}}^{-n},\qquad\text{where }c_{u}=-\frac{\operatorname{Res}(\mathsf{D}_{u}(x),\rho_{D_{u}})}{\rho_{D_{u}}}>0.
\]
\end{lemma}

\begin{proof}
We use the expression of $\mathsf{D}_{u}(x)$ given by \autoref{lem:unlabelled_gf_equalities}. The series $\mathsf{D}^{\mathrm{pal}}_{u}(x)$ is analytic in $|x|<\rho_{B_{u}}$. Indeed, $\mathsf{B}^{\mathrm{sym}}_{u}(x)\leq\mathsf{B}_{u}(x)$ coefficientwise; for $|x|<\rho_{B_{u}}$ we have $|x|^{2}<\rho_{B_{u}}$, so the series in $x^{2}$ converge by \autoref{lem:unlabelled_singularities}; and $|x|^{2}<\rho_{B_{u}}^{2}<\rho_{D_{u}}$, so $|\mathsf{W}_{u}(x^{2})\mathsf{B}_{u}(x^{2})|\leq\mathsf{W}_{u}(|x|^{2})\mathsf{B}_{u}(|x|^{2})<1$.

By \autoref{lem:unlabelled_singularities}, $\mathsf{E}_{u}(x)$, $\mathsf{E}^{\circ}_{u}(x)$, $\mathsf{B}^{\bullet}_{u}(x)$ and $\mathsf{N}_{u}(x)$ are analytic in $|x|<\rho_{B_{u}}$, so $\mathsf{D}_{u}(x)$ is meromorphic in this disc, and its only singularity in the closed disc $|x|\leq\rho_{D_{u}}$ is $\rho_{D_{u}}$. As $\mathsf{N}_{u}(x)$ is non-negative and non-zero, $\mathsf{N}_{u}(\rho_{D_{u}})>0$. As $\rho_{D_{u}}$ is a simple zero of $1-\mathsf{W}_{u}(x)\mathsf{B}_{u}(x)$, it is a simple pole of $\mathsf{D}_{u}(x)$, with residue $-\mathsf{N}_{u}(\rho_{D_{u}})/\bigl(2(\mathsf{W}_{u}\mathsf{B}_{u})'(\rho_{D_{u}})\bigr)<0$. The estimate follows from \autoref{prop:simple_pole}.
\end{proof}

The next lemma is the unlabeled version of \autoref{lem:graphs_without_bulbs_negligible}.

\begin{lemma}\label{lem:unlabelled_graphs_without_bulbs_negligible}
The series $\mathsf{C}^{(0)}_{u}(x)$ is analytic in the disc $|x|<\rho_{B_{u}}$. For every $r$ with $\rho_{D_{u}}<r<\rho_{B_{u}}$, we have $|\Ccal^{(0)}_{n}|=O\bigl((\rho_{D_{u}}/r)^{n}\bigr)\,|\Dcal_{n}|$; in particular, $|\Ccal^{(0)}_{n}|=o(|\Dcal_{n}|)$.
\end{lemma}

\begin{proof}
Let $\rho_{D_{u}}<r<\rho_{B_{u}}$. By \autoref{lem:unlabelled_singularities}, the non-negative series $\mathsf{W}_{u}(x)$, $\mathsf{C}^{(1)}_{u}(x)$ and $\mathsf{C}^{(2)}_{u}(x)$ converge at $r$, so their coefficients of $x^{n}$ are at most $M\,r^{-n}$, for some constant $M$. By \autoref{lem:bound_c0}, which holds for unlabeled graphs, and as $\mathsf{W}_{u}(x)$ counts the isomorphism classes of abstract stems, for $n\geq2$,
\[
|\Ccal^{(0)}_{n}|\leq|\dot{\Scal}_{n}|+|\Ccal^{(1)}_{n+6}|+|\Ccal^{(2)}_{n+6}|\leq M\,r^{-n}+2M\,r^{-n-6}=O(r^{-n}).
\]
So $\mathsf{C}^{(0)}_{u}(x)$ is analytic in $|x|<\rho_{B_{u}}$. With \autoref{lem:unlabelled_connected_with_bulbs}, this gives the estimate.
\end{proof}

\paragraph{Proof of \autoref{th:unlabelled_asymptotics}.}
A graph of $\Ccal$ belongs to $\Ccal^{(k)}$ for exactly one $k\geq0$, so
\[
\mathsf{C}_{u}(x)=\mathsf{D}_{u}(x)+\mathsf{C}^{(0)}_{u}(x).
\]
By \autoref{lem:unlabelled_connected_with_bulbs} and \autoref{lem:unlabelled_graphs_without_bulbs_negligible},
\[
|\Ccal_{n}|\sim c_{u}\,\gamma_{u}^{n},\qquad\text{where }\gamma_{u}=1/\rho_{D_{u}},
\]
and $\rho_{D_{u}}$ is the smallest positive root of $\mathsf{W}_{u}(x)\mathsf{B}_{u}(x)=1$ (\autoref{lem:unlabelled_singularities}(iv)), that is, of
\[
x\exp\Bigl(\sum_{i\geq1}\frac{1}{i}\,\genf{Q}(x^{i})\Bigr)=\frac{1}{\mathsf{B}_{u}(x)}.
\]
By the proof of \autoref{lem:unlabelled_singularities}, $\genf{Q}(x)=\genf{J}^{\circ}(x)-\genf{J}(x)$ and $1/\mathsf{B}_{u}(x)$ are rational functions of $x$. So the number $\rho_{u}$ of \autoref{th:unlabelled_asymptotics} is $\rho_{D_{u}}$.

For the second part, a graph of pathwidth at most two is a multiset of connected graphs of pathwidth at most two, so $\mathsf{G}_{u}(x)=\exp\bigl(\sum_{k\geq1}\mathsf{C}_{u}(x^{k})/k\bigr)$ (see \autoref{sec:singularity_analysis}). By \autoref{lem:unlabelled_connected_with_bulbs} and \autoref{lem:unlabelled_graphs_without_bulbs_negligible}, the function $\mathsf{C}_{u}(x)$ is meromorphic in the disc $|x|<\rho_{B_{u}}$, and its only singularity in the closed disc $|x|\leq\rho_{D_{u}}$ is a simple pole at $\rho_{D_{u}}$, with residue $-c_{u}\,\rho_{D_{u}}$. So
\[
\mathsf{C}_{u}(x)=\frac{c_{u}}{1-x/\rho_{D_{u}}}+\mathsf{K}_{u}(x),
\]
where $\mathsf{K}_{u}(x)$ is a power series with radius of convergence larger than $\rho_{D_{u}}$. As $\rho_{D_{u}}<1$, we can apply \autoref{prop:set_of_simple_pole} to the series $\sum_{k\geq1}\mathsf{C}_{u}(x^{k})/k$, as explained in the paragraph after \autoref{prop:set_of_simple_pole}, with $\alpha=c_{u}$, $\rho=\rho_{D_{u}}$ and
\[
\beta_{u}=\mathsf{K}_{u}(\rho_{D_{u}})+\sum_{k\geq2}\frac{1}{k}\,\mathsf{C}_{u}(\rho_{D_{u}}^{k}),
\]
and we obtain
\[
|\Gcal_{n}|=[x^{n}]\mathsf{G}_{u}(x)\sim\frac{c_{u}^{1/4}e^{c_{u}/2+\beta_{u}}}{2\sqrt{\pi}\,n^{3/4}}\,e^{2\sqrt{c_{u}n}}\,\rho_{D_{u}}^{-n}.
\]
This is \eqref{eq:all_unlabelled_asymptotics}, with $a_{u}=c_{u}^{1/4}e^{c_{u}/2+\beta_{u}}/(2\sqrt{\pi})$ and $b_{u}=2\sqrt{c_{u}}$.
\qed

\paragraph{The series $\mathsf{B}_{u}(x)$.}
Adding the generating functions of \autoref{lem:unlabelled_bulbs}, at $y=1$, we obtain
\[
\mathsf{B}_{u}(x)=\frac{p_{u}(x)}{(1-x)^{3}(1+x)(1-2x)^{2}(1-2x^{2})(1-4x+x^{2})\,h_{u}(x)\,(1-x-3x^{2}+x^{3})},
\]
where $h_{u}(x)=1-7x+9x^{2}-x^{3}$ is the polynomial of \autoref{lem:unlabelled_singularities} and
\begin{multline*}
p_{u}(x)=1-17x+117x^{2}-398x^{3}+579x^{4}+365x^{5}-2680x^{6}+3363x^{7}\\
+789x^{8}-6005x^{9}+5163x^{10}+73x^{11}-2171x^{12}+2837x^{13}-6025x^{14}+4961x^{15}\\
-2322x^{16}+3066x^{17}-1120x^{18}-191x^{19}+148x^{20}-22x^{21}+x^{22}.
\end{multline*}
The factors $1-x$ and $1-2x$ come from $\genf{H}$ and $\genf{S}$; the factor $1+x$ from the series in $x^{2}$ of the eight cases of \autoref{lem:unlabelled_bulbs}; $1-2x^{2}$ from these series and from $\genf{Z}^{*}$; $1-4x+x^{2}$ from the pencils and the series $\seq_{\geq1}(\genf{S}\genf{L}\genf{H})$; $h_{u}(x)$ from the zones; and $1-x-3x^{2}+x^{3}$ from the zones that are fixed by the exchange of the ${\bf B}$-paths (case I.$\beta$.1.1). \autoref{sec:closed_forms} explains how this expression was computed.

\paragraph{Numerical values.}
The coefficients of $\mathsf{B}_{u}(x)$ agree with the numbers of isomorphism classes of abstract bulbs computed by brute force for at most seven non-pole vertices, also when the bulbs are counted by their number of edges ($[x^{n}]\mathsf{B}_{u}(x)=1,1,7,38,230,1352,7833,44353$ for $n=0,\ldots,7$). The $7$ bulbs with two non-pole vertices and the $38$ bulbs with three non-pole vertices are drawn in \autoref{fig:bulbs_two_vertices} and \autoref{fig:bulbs_three_vertices}. The coefficients of $\mathsf{W}_{u}(x)$ agree with the numbers of isomorphism classes of abstract stems with at most eight vertices ($1,1,3,8,27,88,322,1169$). We obtain $\rho_{B_{u}}\approx0.186781$, $1/\rho_{B_{u}}\approx5.353856$, $c_{B_{u}}\approx0.399247$, $\rho_{D_{u}}\approx0.169952$ and $\gamma_{u}=1/\rho_{D_{u}}\approx5.884029$. \autoref{sec:computer_checks} describes how the numbers of bulbs and stems and these values were computed. \autoref{tab:singularities_unlabelled} collects the radii of convergence of the generating functions used in this subsection. The constants $c_{u}$ and $b_{u}$ of \autoref{th:unlabelled_asymptotics} depend on $\mathsf{E}_{u}(x)$ and $\mathsf{E}^{\circ}_{u}(x)$, which we know only through the bounds used above. The constant $a_{u}$ depends, through $\beta_{u}$, also on $\mathsf{C}^{(0)}_{u}(x)$, which we know only through the bound of \autoref{lem:bound_c0}, and on $\mathsf{B}^{\mathrm{sym}}_{u}(x)$, which appears in $\mathsf{D}^{\mathrm{pal}}_{u}(x)$. For these reasons, we do not compute these constants.

\begin{table}[htb]
\renewcommand{\arraystretch}{1.2}
\begin{center}
\begin{tabular}{||c|c||}
\hline
\textbf{Generating function} & \textbf{Radius of convergence}\\
\hline
$\mathsf{W}_{u}(x)$ & $2-\sqrt{3}\approx0.267949$\\
$\mathsf{B}_{u}(x)$, $\mathsf{B}^{\bullet}_{u}(x)$ & $\rho_{B_{u}}\approx0.186781$ (simple pole)\\
$\mathsf{B}^{\mathrm{sym}}_{u}(x)$, $\mathsf{A}_{u}(x)$, $\mathsf{E}_{u}(x)$, $\mathsf{E}^{\circ}_{u}(x)$ & $\geq\rho_{B_{u}}$\\
$\mathsf{C}^{(0)}_{u}(x)$, $\mathsf{C}^{(1)}_{u}(x)$, $\mathsf{C}^{(2)}_{u}(x)$, $\mathsf{D}^{\mathrm{pal}}_{u}(x)$ & $\geq\rho_{B_{u}}$\\
$\mathsf{D}_{u}(x)$, $\mathsf{C}_{u}(x)$ & $\rho_{D_{u}}\approx0.169952$ (simple pole)\\
\hline
\end{tabular}
\end{center}
\caption{The radii of convergence of the generating functions of \autoref{sec:unlabelled_asymptotic_enumeration}. The values are given by \autoref{lem:unlabelled_singularities}, \autoref{lem:bulbs_unlabelled_asymptotics}, \autoref{lem:unlabelled_connected_with_bulbs} and \autoref{lem:unlabelled_graphs_without_bulbs_negligible}, and by $\mathsf{B}^{\mathrm{sym}}_{u}(x)\leq\mathsf{B}_{u}(x)$ coefficientwise.}
\label{tab:singularities_unlabelled}
\end{table}

\section{Limit laws for the number of edges and the number of bulbs}\label{sec:limit_laws}

In this section we show that the number of edges and the number of bulbs of a graph of pathwidth at most two chosen uniformly at random satisfy normal limit laws, for connected graphs and for all graphs, labeled and unlabeled.
Recall that a graph of $\Ccal^{(k)}$ has $k$ bulbs, the trivial bulbs included.
The number of bulbs of a graph of $\Gcal$ is the sum of the numbers of bulbs of its connected components.

\subsection{Results and tools}\label{sec:limit_laws_results}

The next theorem gives the normal limit laws for connected graphs, with the numerical values of the constants.
\autoref{th:limit_laws_all} extends them to all graphs.

\begin{theorem}\label{th:limit_laws_connected}
For $n\geq1$, let $Y^{\Ccal}_{n}$ and $V^{\Ccal}_{n}$ be the number of edges and the number of bulbs of a graph chosen uniformly at random from $\Ccal_{n}$.
There are real numbers $\mu_{Y},\sigma_{Y},\mu_{V},\sigma_{V}>0$ such that
\[
\mathbb{E}[Y^{\Ccal}_{n}]=\mu_{Y}n+O(1),\qquad\operatorname{Var}[Y^{\Ccal}_{n}]=\sigma_{Y}^{2}n+O(1),
\]
and $(Y^{\Ccal}_{n}-\mu_{Y}n)/(\sigma_{Y}\sqrt{n})$ converges in distribution to the standard normal distribution $\mathcal{N}(0,1)$.
The same holds for $V^{\Ccal}_{n}$, with $\mu_{V}$ and $\sigma_{V}$.
Numerically, $\mu_{Y}\approx1.5116$, $\sigma_{Y}^{2}\approx0.2337$, $\mu_{V}\approx0.0862$ and $\sigma_{V}^{2}\approx0.0838$.

The same holds when the graph is chosen uniformly at random among the unlabeled connected graphs of pathwidth at most two with $n$ vertices, with constants $\mu_{Y,u}\approx1.5079$, $\sigma_{Y,u}^{2}\approx0.2482$, $\mu_{V,u}\approx0.0881$ and $\sigma_{V,u}^{2}\approx0.0833$.
\end{theorem}

For all graphs, the expectation has an additional term equal to a real constant times $\sqrt{n}$; this term comes from the essential singularity of the generating function of all graphs.

\begin{theorem}\label{th:limit_laws_all}
For $n\geq1$, let $Y^{\Gcal}_{n}$ and $V^{\Gcal}_{n}$ be the number of edges and the number of bulbs of a graph chosen uniformly at random from $\Gcal_{n}$, and let $\mu_{Y}$, $\sigma_{Y}$, $\mu_{V}$ and $\sigma_{V}$ be the constants of \autoref{th:limit_laws_connected}.
There are real numbers $\kappa_{Y}$ and $\kappa_{V}$ such that
\[
\mathbb{E}[Y^{\Gcal}_{n}]=\mu_{Y}n+\kappa_{Y}\sqrt{n}+O(1),\qquad\operatorname{Var}[Y^{\Gcal}_{n}]=\sigma_{Y}^{2}n+O(\sqrt{n}),
\]
and $(Y^{\Gcal}_{n}-\mu_{Y}n-\kappa_{Y}\sqrt{n})/(\sigma_{Y}\sqrt{n})$ converges in distribution to $\mathcal{N}(0,1)$.
The same holds for $V^{\Gcal}_{n}$, with $\mu_{V}$, $\sigma_{V}$ and $\kappa_{V}$.
The same holds when the graph is chosen uniformly at random among the unlabeled graphs of pathwidth at most two with $n$ vertices, with the constants $\mu_{Y,u}$, $\sigma_{Y,u}$, $\mu_{V,u}$ and $\sigma_{V,u}$ of \autoref{th:limit_laws_connected} and two real numbers $\kappa_{Y,u}$ and $\kappa_{V,u}$.
\end{theorem}

The term $\kappa_{Y}\sqrt{n}$ in \autoref{th:limit_laws_all} has the same order as the standard deviation $\sigma_{Y}\sqrt{n}$.
So, if $\kappa_{Y}\neq0$, the variable $(Y^{\Gcal}_{n}-\mu_{Y}n)/(\sigma_{Y}\sqrt{n})$ converges in distribution to the normal distribution $\mathcal{N}(\kappa_{Y}/\sigma_{Y},1)$, and not to $\mathcal{N}(0,1)$.
In the proof below, $\kappa_{Y}=c'(1)/\sqrt{c}$, where $c(y)$ is an analytic function such that $c(1)$ is the constant $c$ of \autoref{th:labelled_asymptotics}.
As we do not compute $c$, we do not compute $\kappa_{Y}$.

For connected graphs, the proof follows the method of the meromorphic schema \cite[Theorem~IX.9]{Fl08}.
For all graphs, we need the estimate of \autoref{prop:set_of_simple_pole} uniformly in the variable that marks the edges or the bulbs.
We deduce it from an estimate of Laguerre polynomials.
We also use the following bound on the number of edges.

\begin{observation}\label{obs:edge_bound}
Every graph of pathwidth at most two with $m\geq2$ vertices has at most $2m-3$ edges.
\end{observation}

\begin{proof}
Let $G$ be a graph of pathwidth at most two with $m\geq2$ vertices. By \autoref{prop:pw_layouts}, $G$ has a complete layout $\langle v_{1},\ldots,v_{m}\rangle$ of pathwidth at most two. For $i\in[m]$, the neighbors of $v_{i}$ in $\{v_{1},\ldots,v_{i-1}\}$ belong to the support of $v_{i}$, so $v_{i}$ has at most $\min\{i-1,2\}$ of them. Every edge is counted once, at its endpoint that comes later in the layout, so $G$ has at most $0+1+2(m-2)=2m-3$ edges.
\end{proof}

The Laguerre polynomials $L_{n}^{(1)}(t)$, $n\geq0$, are defined by the generating function
\[
\sum_{n\geq0}L_{n}^{(1)}(t)\,z^{n}=\frac{1}{(1-z)^{2}}\exp\Bigl(-\frac{tz}{1-z}\Bigr).
\]
The following estimate is Perron's formula for these polynomials.
In this section, the powers $\alpha^{1/4}$ and $\alpha^{3/4}$ and the square roots of complex numbers $\alpha\notin(-\infty,0]$ are the principal branches.

\begin{proposition}[{\cite[(5.1.9) and Theorem~8.22.3]{Szego75}}]\label{prop:laguerre_asymptotics}
Let $S$ be a compact subset of $\mathbb{C}\setminus(-\infty,0]$.
Then, uniformly for $\alpha\in S$,
\[
L_{n}^{(1)}(-\alpha)=\frac{e^{-\alpha/2}\,n^{1/4}}{2\sqrt{\pi}\,\alpha^{3/4}}\,e^{2\sqrt{\alpha n}}\,\bigl(1+O(n^{-1/2})\bigr).
\]
\end{proposition}

For $\alpha\in\mathbb{C}\setminus(-\infty,0]$ and $n\geq1$, let
\[
\phi_{n}(\alpha)=\frac{\alpha^{1/4}e^{\alpha/2}}{2\sqrt{\pi}\,n^{3/4}}\,e^{2\sqrt{\alpha n}}.
\]

The next lemma is the estimate of \autoref{prop:set_of_simple_pole}, with $\rho=1$, uniformly for $\alpha$ in a compact set and with a factor $g(z)$ in place of $\exp(\mathsf{K}(z))$.
We prove it with \autoref{prop:laguerre_asymptotics}.

\begin{lemma}\label{lem:uniform_set_of_simple_pole}
Let $S$ be a compact subset of $\mathbb{C}\setminus(-\infty,0]$, and let $M>0$ and $R>1$.
There is a constant $C$ such that, for every $\alpha\in S$, every power series $g(z)=\sum_{k\geq0}g_{k}z^{k}$ with $|g_{k}|\leq MR^{-k}$ for all $k\geq0$, and every $n\geq1$,
\[
\Bigl|[z^{n}]\exp\Bigl(\frac{\alpha}{1-z}\Bigr)g(z)-\phi_{n}(\alpha)\,g(1)\Bigr|\leq C\,n^{-1/2}\,|\phi_{n}(\alpha)|.
\]
\end{lemma}

\begin{proof}
In this proof, the constants $C_{1},C_{2},\ldots$ and the constants in the $O$-terms depend only on $S$, $M$ and $R$.
Let $f_{n}(\alpha)=[z^{n}]\exp(\alpha/(1-z))$. As $S\subseteq\mathbb{C}\setminus(-\infty,0]$ and the square root is the principal branch, $\operatorname{Re}\sqrt{\alpha}>0$ for $\alpha\in S$.

First, $f_{n}(\alpha)=\phi_{n}(\alpha)(1+O(n^{-1/2}))$ for $n\geq1$.
Indeed, $\exp(\alpha/(1-z))=e^{\alpha}\exp(\alpha z/(1-z))$, so its derivative is $\alpha e^{\alpha}(1-z)^{-2}\exp(\alpha z/(1-z))$, and, by \autoref{prop:laguerre_asymptotics},
\[
f_{n}(\alpha)=\frac{\alpha e^{\alpha}}{n}\,L_{n-1}^{(1)}(-\alpha)=\phi_{n}(\alpha)\Bigl(1-\frac{1}{n}\Bigr)^{1/4}e^{-2\sqrt{\alpha}(\sqrt{n}-\sqrt{n-1})}\bigl(1+O(n^{-1/2})\bigr)=\phi_{n}(\alpha)\bigl(1+O(n^{-1/2})\bigr),
\]
as $0\leq\sqrt{n}-\sqrt{n-1}\leq1/\sqrt{n}$. This computation is for $n\geq2$. For $n=1$, the claim holds because $f_{1}(\alpha)=\alpha e^{\alpha}$ and $1/\phi_{1}(\alpha)$ are bounded on $S$.

Second, $|e^{2\sqrt{\alpha m}}|=e^{2\sqrt{m}\operatorname{Re}\sqrt{\alpha}}$ increases with $m$, and $\alpha^{1/4}e^{\alpha/2}$ is bounded on $S$ and bounded away from $0$.
With the first step, and as $f_{0}(\alpha)=e^{\alpha}$, this gives $|f_{m}(\alpha)|\leq C_{1}\,n^{3/4}|\phi_{n}(\alpha)|$ for $0\leq m\leq n$.

Third, let $0\leq k\leq n/2$.
Then $\phi_{n-k}(\alpha)/\phi_{n}(\alpha)=(n/(n-k))^{3/4}e^{-w}$, where $w=2\sqrt{\alpha}(\sqrt{n}-\sqrt{n-k})$.
As $\operatorname{Re}w\geq0$ and $0\leq\sqrt{n}-\sqrt{n-k}\leq k/\sqrt{n}$, we have $|e^{-w}-1|\leq|w|\leq C_{2}k/\sqrt{n}$, and $0\leq(n/(n-k))^{3/4}-1\leq2k/n$.
With the first step, applied to $n-k\geq n/2$, this gives $|f_{n-k}(\alpha)/\phi_{n}(\alpha)-1|\leq C_{3}(k+1)/\sqrt{n}$.

Finally, $[z^{n}]\exp(\alpha/(1-z))g(z)=\sum_{k=0}^{n}g_{k}f_{n-k}(\alpha)$, so, by the second and the third steps,
\[
\Bigl|\sum_{k=0}^{n}g_{k}\frac{f_{n-k}(\alpha)}{\phi_{n}(\alpha)}-g(1)\Bigr|
\leq\sum_{k\leq n/2}MR^{-k}\,\frac{C_{3}(k+1)}{\sqrt{n}}+\sum_{n/2<k\leq n}MR^{-k}C_{1}n^{3/4}+\sum_{k>n/2}MR^{-k}=O(n^{-1/2}).\qedhere
\]
\end{proof}

For a single positive real number $\alpha$, that is, $S=\{\alpha\}$, and for $g(z)=\exp(\mathsf{K}(\rho z))$, the substitution $x=\rho z$ and \autoref{lem:uniform_set_of_simple_pole} give the estimate of $[x^{n}]\mathsf{G}(x)$ in \autoref{prop:set_of_simple_pole}.
The last tool is the computation of the mean and the variance from the moment generating function, as in the quasi-powers theorem \cite[Theorem~IX.8]{Fl08}, with an additional term of order $\sqrt{n}$.

\begin{lemma}\label{lem:quasi_powers}
For $n\geq1$, let $Y_{n}$ be a random variable whose values are in a finite set of non-negative integers.
Assume that there are $s_{0}>0$ and functions $\lambda(s)$, $\kappa(s)$ and $\nu(s)$, analytic in the disc $|s|<s_{0}$, with $\lambda(0)=\kappa(0)=\nu(0)=0$ and $\lambda''(0)>0$, such that, uniformly for $|s|<s_{0}$,
\[
\mathbb{E}[e^{sY_{n}}]=\exp\bigl(n\lambda(s)+\sqrt{n}\,\kappa(s)+\nu(s)\bigr)\bigl(1+O(n^{-1/2})\bigr).
\]
Then
\[
\mathbb{E}[Y_{n}]=\lambda'(0)n+\kappa'(0)\sqrt{n}+O(1),\qquad\operatorname{Var}[Y_{n}]=\lambda''(0)n+\kappa''(0)\sqrt{n}+O(1),
\]
and $(Y_{n}-\lambda'(0)n-\kappa'(0)\sqrt{n})/\sqrt{\lambda''(0)n}$ converges in distribution to $\mathcal{N}(0,1)$.
\end{lemma}

\begin{proof}
For $n$ large enough, $\mathbb{E}[e^{sY_{n}}]=\exp(n\lambda(s)+\sqrt{n}\,\kappa(s)+\nu(s)+\ell_{n}(s))$, where $\ell_{n}(s)$ is analytic in the disc $|s|<s_{0}$ and $|\ell_{n}(s)|=O(n^{-1/2})$ there.
By the Cauchy inequalities on the circle $|s|=s_{0}/2$, $\ell_{n}'(0)$ and $\ell_{n}''(0)$ are $O(n^{-1/2})$.
The expectation and the variance of $Y_{n}$ are the first two derivatives at $s=0$ of $n\lambda(s)+\sqrt{n}\,\kappa(s)+\nu(s)+\ell_{n}(s)$, a logarithm of $\mathbb{E}[e^{sY_{n}}]$; this gives the first claim.
Let $t$ be a real number, $\sigma=\sqrt{\lambda''(0)}$ and $s=it/(\sigma\sqrt{n})$.
As $s=O(n^{-1/2})$, the Taylor formula at $s=0$ gives $n\lambda(s)=\lambda'(0)ns-t^{2}/2+O(n^{-1/2})$, $\sqrt{n}\,\kappa(s)=\kappa'(0)\sqrt{n}\,s+O(n^{-1/2})$ and $\nu(s)=O(n^{-1/2})$.
So the characteristic function of $(Y_{n}-\lambda'(0)n-\kappa'(0)\sqrt{n})/(\sigma\sqrt{n})$ at $t$ is
\[
e^{-s(\lambda'(0)n+\kappa'(0)\sqrt{n})}\,\mathbb{E}[e^{sY_{n}}]=e^{-t^{2}/2+O(n^{-1/2})},
\]
which tends to $e^{-t^{2}/2}$, the characteristic function of $\mathcal{N}(0,1)$.
The convergence in distribution follows from Lévy's continuity theorem \cite[Theorem~26.3]{Billingsley:probability}.
\end{proof}

The next lemma computes $\lambda''(0)$ when $\rho(y)$ is defined by an equation $f(\rho(y),y)=1$, and it gives a sufficient condition for $\lambda''(0)>0$, which is a hypothesis of \autoref{lem:quasi_powers}.

\begin{lemma}\label{lem:variability}
Let $f(x,y)=\sum_{a,b\geq0}c_{a,b}x^{a}y^{b}$ be a power series with non-negative coefficients such that $c_{0,b}=0$ for every $b$, and let $r>0$ be such that $f$ converges in a neighborhood of $(r,1)$. Let $\rho(y)$ be a function, analytic in a neighborhood of $1$, such that $\rho(1)=r$, $\rho(y)$ is a positive real number for real $y$ close to $1$, and $f(\rho(y),y)=1$. Let $\lambda(s)=\log(r/\rho(e^{s}))$ and $\theta=\rho'(1)/r$. Then
\[
\lambda''(0)=\frac{\sum_{a,b}c_{a,b}\,r^{a}(a\theta+b)^{2}}{\sum_{a,b}a\,c_{a,b}\,r^{a}}.
\]
In particular, if $f$ contains two monomials $x^{a}y^{b}$ and $x^{a'}y^{b'}$ with $ab'\neq a'b$, then $\lambda''(0)>0$.
\end{lemma}

\begin{proof}
For real $s$ close to $0$, let $\psi(s)=\log\rho(e^{s})$, so that $\lambda(s)=\psi(0)-\psi(s)$, $\psi(0)=\log r$ and $\psi'(0)=\theta$. The equation $f(\rho(e^{s}),e^{s})=1$ reads $\sum_{a,b}c_{a,b}e^{a\psi(s)+bs}=1$, and the series can be differentiated term by term. Differentiating once and twice gives
\[
\sum_{a,b}c_{a,b}e^{a\psi(s)+bs}\bigl(a\psi'(s)+b\bigr)=0,\qquad
\sum_{a,b}c_{a,b}e^{a\psi(s)+bs}\Bigl(\bigl(a\psi'(s)+b\bigr)^{2}+a\psi''(s)\Bigr)=0.
\]
At $s=0$, $e^{a\psi(0)}=r^{a}$, and the second equation gives the formula for $\lambda''(0)=-\psi''(0)$. Its denominator is at least $\sum_{a,b}c_{a,b}r^{a}=f(r,1)=1$, because $c_{0,b}=0$ for every $b$. If $f$ contains $x^{a}y^{b}$ and $x^{a'}y^{b'}$ with $ab'\neq a'b$, then $a\theta+b$ and $a'\theta+b'$ are not both zero, so the numerator is positive.
\end{proof}

\subsection{Proofs}\label{sec:limit_laws_proofs}

\paragraph{Proof of \autoref{th:limit_laws_connected} and \autoref{th:limit_laws_all}.}
We give the proof for the number of edges of labeled graphs, and then the changes for the number of bulbs and for unlabeled graphs.

\emph{The equations.}
Let $\mathsf{W}(x,y)$ be the series of \autoref{tab:labelled_basic_gf}, let $\mathsf{B}(x,y)=\mathsf{B}^{\circ}(x,y)+\mathsf{B}^{\bullet}(x,y)$ be the series of bulbs of \autoref{sec:exact_counting}, where $\mathsf{B}^{\circ}(x,y)=y$ counts the trivial bulb, and let $\mathsf{C}(x,y)$, $\mathsf{C}^{(k)}(x,y)$, $\mathsf{E}(x,y)$ and $\mathsf{E}^{\circ}(x,y)$ be the generating functions of the classes of \autoref{lem:gf_equalities}, where $y$ marks the edges.
In the proof of \autoref{lem:gf_equalities}, two pieces of a graph (bulbs, stems and ends) have at most one common vertex, so every edge of the graph belongs to exactly one piece.
Hence \eqref{eq:gf_c1}, \eqref{eq:gf_ck}, \eqref{eq:gf_d} and \eqref{eq:connected_split_exact} hold with the variable $y$, and, with all series taken at $(x,y)$,
\begin{equation}\label{eq:bivariate_c}
\mathsf{C}=\frac{\mathsf{M}}{1-\mathsf{W}\mathsf{B}},\qquad\text{where }\mathsf{M}=\bigl(\mathsf{C}^{(0)}+\mathsf{C}^{(1)}\bigr)\bigl(1-\mathsf{W}\mathsf{B}\bigr)+\mathsf{N}\text{ and }\mathsf{N}=\frac{1}{2}\bigl(\mathsf{E}\mathsf{B}^{\bullet}+y\,\mathsf{E}^{\circ}\bigr)^{2}\mathsf{W}.
\end{equation}
The series $\mathsf{N}(x,1)$ is the series $\mathsf{N}(x)$ of the proof of \autoref{lem:connected_with_bulbs}.

\emph{Analyticity.}
Each of the series $\mathsf{W}$, $\mathsf{B}$, $\mathsf{E}$, $\mathsf{E}^{\circ}$, $\mathsf{C}^{(0)}$, $\mathsf{C}^{(1)}$ and $\mathsf{C}$ is non-negative, and its terms $x^{n}y^{\ell}$ come from graphs of pathwidth at most two (subgraphs of graphs of $\Ccal$) with $\ell$ edges and with $n$ vertices, or, for bulbs, with $n+2$ vertices.
By \autoref{obs:edge_bound}, its coefficient of $x^{n}y^{\ell}$ is zero if $\ell>2n+1$.
Hence, if $\mathsf{X}(x,y)$ is one of these series and $y_{1}\geq1$, then, for $|y|\leq y_{1}$,
\begin{equation}\label{eq:edge_bound_series}
|\mathsf{X}(x,y)|\leq\sum_{n,\ell}\bigl([x^{n}y^{\ell}]\mathsf{X}\bigr)\,|x|^{n}y_{1}^{2n+1}=y_{1}\,\mathsf{X}(|x|y_{1}^{2},1).
\end{equation}
By \autoref{lem:labelled_singularities} and \autoref{lem:graphs_without_bulbs_negligible}, the series $\mathsf{W}$, $\mathsf{B}$, $\mathsf{E}$, $\mathsf{E}^{\circ}$, $\mathsf{C}^{(0)}$ and $\mathsf{C}^{(1)}$ converge at $(t,1)$ for $0\leq t<\rho_{B}$.
Let $r$ and $y_{1}$ be real numbers with $\rho_{D}<r<\rho_{B}$, $y_{1}>1$ and $ry_{1}^{2}<\rho_{B}$.
By \eqref{eq:edge_bound_series}, these six series converge absolutely for $|x|<r$ and $|y|<y_{1}$, so $\mathsf{M}$ and $1-\mathsf{W}\mathsf{B}$ are analytic there.

\emph{The pole.}
By \autoref{lem:labelled_singularities}(iv), $\rho_{D}$ is the only zero of $1-\mathsf{W}(x,1)\mathsf{B}(x,1)$ in the closed disc $|x|\leq\rho_{D}$, and it is a simple zero.
As the zeros of this function in the disc $|x|<r$ are isolated, there is $r'$ with $\rho_{D}<r'<r$ such that $\rho_{D}$ is its only zero in the closed disc $|x|\leq r'$.
The series $\mathsf{W}\mathsf{B}$ is non-negative and contains the term $xy$ (the stem with one vertex and the trivial bulb), so its partial derivative with respect to $y$ at $(\rho_{D},1)$ is positive; its partial derivative with respect to $x$ at $(\rho_{D},1)$ is positive by the proof of \autoref{lem:labelled_singularities}(iv).
By the implicit function theorem, there are $\eta>0$ and a function $\rho_{D}(y)$, analytic in the disc $|y-1|<\eta$, such that $\rho_{D}(1)=\rho_{D}$ and $\mathsf{W}(\rho_{D}(y),y)\mathsf{B}(\rho_{D}(y),y)=1$.
By Rouché's theorem on the circle $|x|=r'$, after decreasing $\eta$, for $|y-1|<\eta$ the function $1-\mathsf{W}(x,y)\mathsf{B}(x,y)$ has exactly one zero in the closed disc $|x|\leq r'$, the simple zero $\rho_{D}(y)$. If $y$ is real, then $\rho_{D}(y)$ is real, because its complex conjugate is also a zero of this function in this disc; so $\rho_{D}(y)$ is a positive real number for real $y$ close to $1$.
For $|y-1|<\eta$, let
\[
c(y)=\frac{\mathsf{M}(\rho_{D}(y),y)}{\rho_{D}(y)\,\partial_{x}(\mathsf{W}\mathsf{B})(\rho_{D}(y),y)}\qquad\text{and}\qquad\mathsf{K}(x,y)=\mathsf{C}(x,y)-\frac{c(y)}{1-x/\rho_{D}(y)}.
\]
The function $c(y)$ is analytic, because $\rho_{D}(y)\neq0$ (as $\mathsf{W}(0,y)=0$) and $\partial_{x}(\mathsf{W}\mathsf{B})(\rho_{D}(y),y)\neq0$ (as $\rho_{D}(y)$ is a simple zero of $1-\mathsf{W}(x,y)\mathsf{B}(x,y)$). As $\mathsf{M}(\rho_{D},1)=\mathsf{N}(\rho_{D},1)$, the proof of \autoref{lem:connected_with_bulbs} shows that $c(1)$ is the constant $c>0$ of \autoref{th:labelled_asymptotics}.
The residue of $\mathsf{C}(x,y)$ at $x=\rho_{D}(y)$ is $-c(y)\rho_{D}(y)$, which is also the residue of $c(y)/(1-x/\rho_{D}(y))$.
So, for $|y-1|<\eta$, $\mathsf{K}(x,y)$ is analytic in $x$ in the disc $|x|<r'$, and, by the Cauchy integral formula on the circle $|x|=r'$, it is analytic in $(x,y)$.
After decreasing $\eta$, there are real numbers $r_{1}<r'$, $q<1$ and $M_{1}$ such that, for $|y-1|\leq\eta$, we have $|\rho_{D}(y)|\leq qr_{1}$, $|c(y)-c|\leq c/2$, and $|\mathsf{K}(x,y)|\leq M_{1}$ for $|x|\leq r_{1}$.

\emph{Connected graphs.}
By the Cauchy inequalities, $|[x^{n}]\mathsf{K}(x,y)|\leq M_{1}r_{1}^{-n}$, so, uniformly for $|y-1|\leq\eta$,
\[
[x^{n}]\mathsf{C}(x,y)=c(y)\rho_{D}(y)^{-n}+[x^{n}]\mathsf{K}(x,y)=c(y)\rho_{D}(y)^{-n}\bigl(1+O(q^{n})\bigr).
\]
The probability generating function of $Y^{\Ccal}_{n}$ is $\mathbb{E}[y^{Y^{\Ccal}_{n}}]=[x^{n}]\mathsf{C}(x,y)/[x^{n}]\mathsf{C}(x,1)$.
So there is $s_{0}>0$ such that, uniformly for $|s|<s_{0}$,
\[
\mathbb{E}[e^{sY^{\Ccal}_{n}}]=\exp\bigl(n\lambda(s)+\nu_{1}(s)\bigr)\bigl(1+O(q^{n})\bigr),\qquad\text{where }\lambda(s)=\log\frac{\rho_{D}}{\rho_{D}(e^{s})}\text{ and }\nu_{1}(s)=\log\frac{c(e^{s})}{c}.
\]
By \autoref{lem:quasi_powers} with $\kappa=0$, the claims of \autoref{th:limit_laws_connected} on $Y^{\Ccal}_{n}$ hold with
\[
\mu_{Y}=\lambda'(0)=-\frac{\rho_{D}'(1)}{\rho_{D}},\qquad\sigma_{Y}^{2}=\lambda''(0)=-\frac{\rho_{D}''(1)}{\rho_{D}}-\frac{\rho_{D}'(1)}{\rho_{D}}+\Bigl(\frac{\rho_{D}'(1)}{\rho_{D}}\Bigr)^{2},
\]
provided that $\lambda''(0)>0$.
By the implicit function theorem, $\rho_{D}'(1)=-\partial_{y}(\mathsf{W}\mathsf{B})(\rho_{D},1)/\partial_{x}(\mathsf{W}\mathsf{B})(\rho_{D},1)$, so the two partial derivatives computed above give $\mu_{Y}>0$.
The series $\mathsf{W}\mathsf{B}$ contains the monomials $xy$ (the stem with one vertex and the trivial bulb) and $x^{2}y^{3}$ (the stem with one vertex and the bulb with one non-pole vertex, whose graph is a triangle), so $\lambda''(0)>0$ by \autoref{lem:variability}, applied to $f=\mathsf{W}\mathsf{B}$. A numerical computation of $\rho_{D}(y)$ for $y$ close to $1$, from the expressions of $\mathsf{W}(x,y)$ and $\mathsf{B}(x,y)$, gives the values of $\mu_{Y}$ and $\sigma_{Y}^{2}$ in \autoref{th:limit_laws_connected} (see \autoref{sec:computer_checks}).

\emph{All graphs.}
The number of edges of a graph is the sum of the numbers of edges of its connected components, so the generating function of $\Gcal$, with the variable $y$, is $\mathsf{G}(x,y)=\exp(\mathsf{C}(x,y))$.
With the substitution $x=\rho_{D}(y)z$,
\[
[x^{n}]\mathsf{G}(x,y)=\rho_{D}(y)^{-n}\,[z^{n}]\exp\Bigl(\frac{c(y)}{1-z}\Bigr)g_{y}(z),\qquad\text{where }g_{y}(z)=\exp\bigl(\mathsf{K}(\rho_{D}(y)z,y)\bigr).
\]
For $|z|\leq1/q$, we have $|\rho_{D}(y)z|\leq r_{1}$, so $|g_{y}(z)|\leq e^{M_{1}}$, and, by the Cauchy inequalities, $|[z^{k}]g_{y}(z)|\leq e^{M_{1}}q^{k}$.
Also, $|g_{y}(1)|\geq e^{-M_{1}}$.
By \autoref{lem:uniform_set_of_simple_pole}, with $S=\{\alpha:|\alpha-c|\leq c/2\}$, $M=e^{M_{1}}$ and $R=1/q$, uniformly for $|y-1|\leq\eta$,
\[
[x^{n}]\mathsf{G}(x,y)=\rho_{D}(y)^{-n}\,\phi_{n}(c(y))\,e^{\beta(y)}\bigl(1+O(n^{-1/2})\bigr),\qquad\text{where }\beta(y)=\mathsf{K}(\rho_{D}(y),y).
\]
For $y=1$, this is the estimate in the proof of \autoref{th:labelled_asymptotics}.
As $\mathbb{E}[y^{Y^{\Gcal}_{n}}]=[x^{n}]\mathsf{G}(x,y)/[x^{n}]\mathsf{G}(x,1)$, there is $s_{0}>0$ such that, uniformly for $|s|<s_{0}$,
\[
\mathbb{E}[e^{sY^{\Gcal}_{n}}]=\exp\bigl(n\lambda(s)+\sqrt{n}\,\kappa(s)+\nu_{2}(s)\bigr)\bigl(1+O(n^{-1/2})\bigr),
\]
where $\lambda(s)$ is as above, $\kappa(s)=2\sqrt{c(e^{s})}-2\sqrt{c}$ and
\[
\nu_{2}(s)=\frac{1}{4}\log\frac{c(e^{s})}{c}+\frac{c(e^{s})-c}{2}+\beta(e^{s})-\beta(1).
\]
By \autoref{lem:quasi_powers}, the claims of \autoref{th:limit_laws_all} on $Y^{\Gcal}_{n}$ hold, with $\kappa_{Y}=\kappa'(0)=c'(1)/\sqrt{c}$.

\emph{The number of bulbs.}
Let $y=1$, and let $v$ be a variable that marks the bulbs. In the names $\mathsf{C}(x,v)$, $\mathsf{M}(x,v)$ and $\rho_{D}(v)$, the variable $v$ shows that the bulbs are marked: these functions are not $\mathsf{C}(x,y)$, $\mathsf{M}(x,y)$ and $\rho_{D}(y)$ evaluated at $y=v$, and the same holds for $\rho_{D_{u}}(v)$ and $\rho_{D_{u}}(y)$ below.
By \eqref{eq:gf_c1} and \eqref{eq:gf_ck}, the generating functions with the variable $v$ are obtained by replacing $\mathsf{B}^{\circ}$ and $\mathsf{B}^{\bullet}$ with $v\mathsf{B}^{\circ}$ and $v\mathsf{B}^{\bullet}$; the series $\mathsf{W}$, $\mathsf{E}$, $\mathsf{E}^{\circ}$ and $\mathsf{C}^{(0)}$ do not depend on $v$.
So
\[
\mathsf{C}(x,v)=\mathsf{C}^{(0)}(x)+v\,\mathsf{C}^{(1)}(x)+\frac{v^{2}\mathsf{N}(x)}{1-v\mathsf{W}(x)\mathsf{B}(x)}.
\]
The proof above applies with $v$ in place of $y$, with $v\mathsf{W}(x)\mathsf{B}(x)$ in place of $\mathsf{W}(x,y)\mathsf{B}(x,y)$, and with $\mathsf{M}(x,v)=(\mathsf{C}^{(0)}+v\mathsf{C}^{(1)})(1-v\mathsf{W}\mathsf{B})+v^{2}\mathsf{N}$.
The functions $v\mathsf{W}(x)\mathsf{B}(x)$ and $\mathsf{M}(x,v)$ are analytic for $|x|<\rho_{B}$ and every $v$, and the partial derivative of $v\mathsf{W}(x)\mathsf{B}(x)$ with respect to $v$ at $(\rho_{D},1)$ is $\mathsf{W}(\rho_{D})\mathsf{B}(\rho_{D})=1$, so $\mu_{V}>0$, as for $\mu_{Y}$.
The bulbs of a graph of $\Gcal$ are the bulbs of its connected components, so $\exp(\mathsf{C}(x,v))$ is the generating function of $\Gcal$ with the variable $v$.
The series $v\mathsf{W}(x)\mathsf{B}(x)$ contains the monomials $vx$ (the stem with one vertex and the trivial bulb) and $vx^{2}$ (the stem with one edge and the trivial bulb), so $\sigma_{V}^{2}>0$ by \autoref{lem:variability}, applied to $f=v\mathsf{W}(x)\mathsf{B}(x)$. A numerical computation of the zero $\rho_{D}(v)$ of $1-v\mathsf{W}(x)\mathsf{B}(x)$ for $v$ close to $1$ gives the values of $\mu_{V}$ and $\sigma_{V}^{2}$.

\emph{Unlabeled graphs.}
The proof is the same for unlabeled graphs, with ordinary generating functions and the following changes.
In the proof of \autoref{lem:unlabelled_gf_equalities}, the pieces of a graph also meet only in poles.
So, with the variable $y$,
\[
\mathsf{C}_{u}=\mathsf{C}^{(0)}_{u}+\frac{1}{2}\Bigl(\mathsf{E}_{u}^{2}\mathsf{B}^{\bullet}_{u}+y\,(\mathsf{E}^{\circ}_{u})^{2}+\frac{\mathsf{N}_{u}}{1-\mathsf{W}_{u}\mathsf{B}_{u}}+\mathsf{D}^{\mathrm{pal}}_{u}\Bigr),\qquad\mathsf{N}_{u}=\bigl(\mathsf{E}_{u}\mathsf{B}^{\bullet}_{u}+y\,\mathsf{E}^{\circ}_{u}\bigr)^{2}\mathsf{W}_{u},
\]
where the series without argument are taken at $(x,y)$, and
\[
\mathsf{D}^{\mathrm{pal}}_{u}=\mathsf{E}_{u}(x^{2},y^{2})\,\mathsf{B}^{\mathrm{sym},\bullet}_{u}+y\,\mathsf{E}^{\circ}_{u}(x^{2},y^{2})+\bigl(\mathsf{E}_{u}\mathsf{B}^{\bullet}_{u}+y\,\mathsf{E}^{\circ}_{u}\bigr)(x^{2},y^{2})\cdot\frac{\mathsf{W}_{u}+\mathsf{W}_{u}(x^{2},y^{2})\,\mathsf{B}^{\mathrm{sym}}_{u}}{1-\mathsf{W}_{u}(x^{2},y^{2})\,\mathsf{B}_{u}(x^{2},y^{2})},
\]
with $\mathsf{B}^{\mathrm{sym}}_{u}=y+\mathsf{B}^{\mathrm{sym},\bullet}_{u}$.
The series $\mathsf{W}_{u}$, $\mathsf{B}_{u}$, $\mathsf{B}^{\mathrm{sym}}_{u}$, $\mathsf{E}_{u}$, $\mathsf{E}^{\circ}_{u}$, $\mathsf{C}^{(0)}_{u}$ and $\mathsf{C}_{u}$ satisfy \eqref{eq:edge_bound_series}, and, by \autoref{lem:unlabelled_singularities} and \autoref{lem:unlabelled_graphs_without_bulbs_negligible}, and as $\mathsf{B}^{\mathrm{sym}}_{u}\leq\mathsf{B}_{u}$ coefficientwise, the first six of them converge at $(t,1)$ for $0\leq t<\rho_{B_{u}}$.
We choose $r$ and $y_{1}$ with $\rho_{D_{u}}<r<\rho_{B_{u}}$, $y_{1}>1$, $ry_{1}^{2}<\rho_{B_{u}}$, $y_{1}^{4}\,\mathsf{W}_{u}(r^{2}y_{1}^{4},1)\,\mathsf{B}_{u}(r^{2}y_{1}^{4},1)<1$ and $y_{1}^{3}r<1$; this choice is possible because $r^{2}<\rho_{B_{u}}^{2}<\rho_{D_{u}}$ and $r<\rho_{B_{u}}<1$.
Then, for $|x|<r$ and $|y|<y_{1}$, the series taken at $(x^{2},y^{2})$ converge absolutely, and $|\mathsf{W}_{u}(x^{2},y^{2})\mathsf{B}_{u}(x^{2},y^{2})|<1$ by \eqref{eq:edge_bound_series}, so $\mathsf{D}^{\mathrm{pal}}_{u}$ is analytic there.
The rest of the proof for connected graphs is the same, with $\mathsf{M}_{u}=\bigl(\mathsf{C}^{(0)}_{u}+\frac{1}{2}(\mathsf{E}_{u}^{2}\mathsf{B}^{\bullet}_{u}+y\,(\mathsf{E}^{\circ}_{u})^{2}+\mathsf{D}^{\mathrm{pal}}_{u})\bigr)(1-\mathsf{W}_{u}\mathsf{B}_{u})+\frac{1}{2}\mathsf{N}_{u}$ in place of $\mathsf{M}$, and with \autoref{lem:unlabelled_singularities}(iv) and \autoref{lem:unlabelled_connected_with_bulbs} in place of \autoref{lem:labelled_singularities}(iv) and \autoref{lem:connected_with_bulbs}.
For all graphs, the generating function is $\mathsf{G}_{u}(x,y)=\exp\bigl(\sum_{k\geq1}\mathsf{C}_{u}(x^{k},y^{k})/k\bigr)$.
Let $|x|<r$, $|y|<y_{1}$ and $k\geq2$, and let $\tau=ry_{1}^{2}<1$.
By \eqref{eq:edge_bound_series}, and as $\mathsf{C}_{u}$ has no constant term, $|\mathsf{C}_{u}(x^{k},y^{k})|\leq y_{1}^{k}\,\mathsf{C}_{u}(\tau^{k},1)\leq y_{1}^{k}\tau^{k-2}\,\mathsf{C}_{u}(\tau^{2},1)$, and $\mathsf{C}_{u}(\tau^{2},1)$ is finite because $\tau^{2}<\rho_{B_{u}}^{2}<\rho_{D_{u}}$.
As $y_{1}\tau<1$, the series $\sum_{k\geq2}\mathsf{C}_{u}(x^{k},y^{k})/k$ is analytic for $|x|<r$ and $|y|<y_{1}$, and we add it to $\mathsf{K}_{u}(x,y)$.
For the number of bulbs, the same formulas hold with $v$ in place of $y$, where $\mathsf{B}^{\bullet}_{u}$ and $\mathsf{B}^{\mathrm{sym},\bullet}_{u}$ are multiplied by $v$ and the series $\mathsf{W}_{u}$, $\mathsf{E}_{u}$, $\mathsf{E}^{\circ}_{u}$ and $\mathsf{C}^{(0)}_{u}$ do not depend on $v$; a graph with $n$ vertices has at most $n-1$ bulbs, as its poles are distinct, so \eqref{eq:edge_bound_series} also holds with $v$.
A numerical computation of $\rho_{D_{u}}(y)$ and $\rho_{D_{u}}(v)$ for $y$ and $v$ close to $1$, from the expressions of $\mathsf{W}_{u}(x,y)$ and $\mathsf{B}_{u}(x,y)$, gives the values of the unlabeled constants in \autoref{th:limit_laws_connected}. The series $\mathsf{W}_{u}(x,y)\mathsf{B}_{u}(x,y)$ and $v\mathsf{W}_{u}(x)\mathsf{B}_{u}(x)$ contain the same monomials as in the labeled case, so $\sigma_{Y,u}^{2}>0$ and $\sigma_{V,u}^{2}>0$ by \autoref{lem:variability}.
\qed

\paragraph{Non-trivial bulbs.}
If only the non-trivial bulbs are counted, the same proof applies, with $\mathsf{B}^{\circ}+w\mathsf{B}^{\bullet}$ in place of $\mathsf{B}$, where $w$ marks the non-trivial bulbs, and it gives a normal limit law for the number of non-trivial bulbs.
For a graph chosen uniformly at random from $\Ccal_{n}$, the mean and the variance of the number of non-trivial bulbs are $\mu_{V^{\bullet}}n+O(1)$ and $\sigma_{V^{\bullet}}^{2}n+O(1)$, with $\mu_{V^{\bullet}}\approx0.0664$ and $\sigma_{V^{\bullet}}^{2}\approx0.0384$; for unlabeled connected graphs, they are $\mu_{V^{\bullet},u}n+O(1)$ and $\sigma_{V^{\bullet},u}^{2}n+O(1)$, with $\mu_{V^{\bullet},u}\approx0.0679$ and $\sigma_{V^{\bullet},u}^{2}\approx0.0381$.
The partial derivative of $\mathsf{W}(x)\bigl(1+w\mathsf{B}^{\bullet}(x)\bigr)$ with respect to $w$ at $(\rho_{D},1)$ is $\mathsf{W}(\rho_{D})\mathsf{B}^{\bullet}(\rho_{D})>0$, so $\mu_{V^{\bullet}}>0$, as for $\mu_{Y}$.
The series $\mathsf{W}(x)\bigl(1+w\mathsf{B}^{\bullet}(x)\bigr)$ contains the monomials $x$ (the stem with one vertex and the trivial bulb) and $wx^{2}$ (the stem with one vertex and the bulb whose graph is a triangle), so $\sigma_{V^{\bullet}}^{2}>0$ by \autoref{lem:variability}; the same holds in the unlabeled case.
For all graphs, the mean has an additional term equal to a real constant times $\sqrt{n}$, as in \autoref{th:limit_laws_all}.

\paragraph{Edges of bulbs.}
The same method gives a normal limit law for the number of edges of an abstract bulb chosen uniformly at random among the abstract bulbs whose non-pole vertices are labeled with $[n]$, with mean $\mu_{B}n+O(1)$ and variance $\sigma_{B}^{2}n+O(1)$, where $\mu_{B}\approx1.5642$ and $\sigma_{B}^{2}\approx0.2216$.
The proof differs from the proof for connected graphs in the following points; it does not use \autoref{obs:edge_bound}, as the closed forms of the series give the analyticity.
Let $\mathsf{I}(x,y)=\square+\triangledown+\triangleup$, where the three series depend on $y$, so that $\genf{F}=1/(1-\mathsf{I})$.
By \autoref{tab:labelled_basic_gf} and the proof of \autoref{lem:labelled_singularities}(ii), the generating function of every case, with the variable $y$, is obtained by sums, differences and products from polynomials in $x$ and $y$, from $e^{xy}$ and $e^{xy^{2}}$, and from the inverses of the functions $1-y\genf{H}$, $1-y(\genf{H}+\genf{L}\genf{H})$, $1-\genf{S}\genf{L}\genf{H}$ and $1-\mathsf{I}$.
As in the proof of \autoref{lem:bulbs_labelled_asymptotics}, we get $\mathsf{B}(x,y)=\mathsf{U}_{0}(x,y)+\mathsf{U}_{1}(x,y)\genf{F}(x,y)$, where $\mathsf{U}_{0}$ and $\mathsf{U}_{1}$ do not involve the inverse of $1-\mathsf{I}$.
At $y=1$, the first three functions are $1-xe^{x}$, $1-2xe^{2x}$ and $1-\genf{S}\genf{L}\genf{H}$, and they do not vanish in the disc $|x|<\xi/2$ (proof of \autoref{lem:labelled_singularities}(ii)).
The function $1-\mathsf{I}(x,1)$ has a simple zero at $\rho_{B}$ and no other zero in the closed disc $|x|\leq\rho_{B}$ (proof of \autoref{lem:bulbs_labelled_asymptotics}). As its zeros are isolated, there is $r'$ with $\rho_{B}<r'<\xi/2$ such that $\rho_{B}$ is its only zero in the closed disc $|x|\leq r'$.
As this disc is compact, there is $\eta>0$ such that $\mathsf{U}_{0}$, $\mathsf{U}_{1}$ and $\mathsf{I}$ are analytic in a neighborhood of the set of pairs $(x,y)$ with $|x|\leq r'$ and $|y-1|\leq\eta$.
The series $\mathsf{I}$ is non-negative and contains the term $2xy^{2}$, so its partial derivative with respect to $x$ at $(\rho_{B},1)$ is positive.
As in the proof for connected graphs, the implicit function theorem and Rouché's theorem on the circle $|x|=r'$ give, after decreasing $\eta$, a function $\rho_{B}(y)$, analytic for $|y-1|<\eta$, such that $\rho_{B}(1)=\rho_{B}$ and, for $|y-1|<\eta$, $\rho_{B}(y)$ is the only zero of $1-\mathsf{I}(x,y)$ in the closed disc $|x|\leq r'$, and this zero is simple.
By \autoref{lem:bulbs_labelled_asymptotics}, $\mathsf{B}(x,1)$ has a pole at $\rho_{B}$, so $\mathsf{U}_{1}(\rho_{B},1)\neq0$.
The rest of the proof for connected graphs applies, with $\mathsf{B}$, $\mathsf{U}_{0}(1-\mathsf{I})+\mathsf{U}_{1}$ and $\mathsf{I}$ in place of $\mathsf{C}$, $\mathsf{M}$ and $\mathsf{W}\mathsf{B}$; the constant $c(1)$ is then the constant $c_{B}>0$ of \autoref{lem:bulbs_labelled_asymptotics}.
By \autoref{lem:variability}, applied to $f=\mathsf{I}$, which contains the monomials $xy^{2}$ and $x^{2}y^{3}$, we have $\sigma_{B}^{2}>0$.
For the isomorphism classes of abstract bulbs with $n$ non-pole vertices, the same proof applies, with the series of \autoref{lem:unlabelled_bulbs} and with the disc $|x|<2-\sqrt{3}$ of \autoref{lem:unlabelled_singularities}(ii) in place of the disc $|x|<\xi/2$; the series $\mathsf{I}$ also contains the monomials $xy^{2}$ and $x^{2}y^{3}$. The mean and the variance are $\mu_{B_{u}}n+O(1)$ and $\sigma_{B_{u}}^{2}n+O(1)$, with $\mu_{B_{u}}\approx1.5614$ and $\sigma_{B_{u}}^{2}\approx0.2400$.

\section{Concluding remarks}\label{sec:concluding_remarks}

The number of labeled graphs of pathwidth at most two with $n$ vertices is asymptotically $a\,n^{-3/4}e^{b\sqrt{n}}\gamma^{n}n!$, with $\gamma\approx5.68479$ (\autoref{th:labelled_asymptotics}), and the number of unlabeled ones is asymptotically $a_{u}\,n^{-3/4}e^{b_{u}\sqrt{n}}\gamma_{u}^{n}$, with $\gamma_{u}\approx5.88403$ (\autoref{th:unlabelled_asymptotics}).
In both cases, the generating function of the connected graphs has a simple pole at its radius of convergence, and this pole is the smallest positive zero of $1-\mathsf{W}(x)\mathsf{B}(x)$, respectively of $1-\mathsf{W}_{u}(x)\mathsf{B}_{u}(x)$.
The factor $1/(1-\mathsf{W}\mathsf{B})$ counts the sequences of stems and bulbs of \autoref{lem:gf_equalities}, that is, the linear structure of the connected graphs of $\Gcal$.
In \autoref{sec:limit_laws}, the pole of this factor, as a function of a second variable that marks the edges or the bulbs, gives normal limit laws for the number of edges and for the number of bulbs, for connected graphs and for all graphs, labeled and unlabeled (\autoref{th:limit_laws_connected} and \autoref{th:limit_laws_all}). At the end of \autoref{sec:limit_laws}, the same method gives normal limit laws for the number of non-trivial bulbs and for the number of edges of an abstract bulb chosen uniformly at random.

\paragraph{Connectivity.}
By \autoref{th:labelled_asymptotics}, the probability that a graph chosen uniformly at random from $\Gcal_{n}$ is connected is
\[
\frac{|\Ccal_{n}|}{|\Gcal_{n}|}\sim\frac{c}{a}\,n^{3/4}e^{-b\sqrt{n}},
\]
and this probability tends to $0$ when $n\to\infty$.
By \autoref{th:unlabelled_asymptotics}, the same holds for unlabeled graphs, with $c_{u}$, $a_{u}$ and $b_{u}$ in place of $c$, $a$ and $b$.

\paragraph{Automorphisms.}
A graph with $n$ vertices has at most $n!$ labelings, so $\gamma\leq\gamma_{u}$; for graphs of pathwidth at most two, $\gamma\approx5.68479<\gamma_{u}\approx5.88403$.
From $\gamma<\gamma_{u}$ we obtain a lower bound on the number of automorphisms of a random unlabeled graph of pathwidth at most two.
Let $\Ucal_{n}$ be a set of representatives of the isomorphism classes of the graphs of $\Gcal_{n}$, and let $H_{n}$ be chosen uniformly at random from $\Ucal_{n}$.
A graph $H\in\Ucal_{n}$ is isomorphic to exactly $n!/|\mathsf{Aut}(H)|$ graphs of $\Gcal_{n}$, so, by \autoref{th:labelled_asymptotics} and \autoref{th:unlabelled_asymptotics},
\[
\mathbb{E}\bigl[1/|\mathsf{Aut}(H_{n})|\bigr]=\frac{|\Gcal_{n}|}{n!\,|\Ucal_{n}|}\sim\frac{a}{a_{u}}\,e^{(b-b_{u})\sqrt{n}}\Bigl(\frac{\gamma}{\gamma_{u}}\Bigr)^{n}.
\]
By Markov's inequality, the probability that $|\mathsf{Aut}(H_{n})|\leq(\gamma_{u}/\gamma)^{n/2}$ is at most
\[
(\gamma_{u}/\gamma)^{n/2}\,\mathbb{E}\bigl[1/|\mathsf{Aut}(H_{n})|\bigr],
\]
and this bound is asymptotically $\frac{a}{a_{u}}\,e^{(b-b_{u})\sqrt{n}}(\gamma/\gamma_{u})^{n/2}$, which tends to $0$, as $\gamma<\gamma_{u}$.
So, with probability tending to $1$, $H_{n}$ has more than $(\gamma_{u}/\gamma)^{n/2}>1.017^{n}$ automorphisms.
The same argument applies to connected graphs, with $c$ and $c_{u}$ in place of $a\,e^{b\sqrt{n}}$ and $a_{u}e^{b_{u}\sqrt{n}}$.

\paragraph{Open problems.}
\begin{itemize}
\item The constants $c$, $a$ and $b$ of \autoref{th:labelled_asymptotics}, the constants $c_{u}$, $a_{u}$ and $b_{u}$ of \autoref{th:unlabelled_asymptotics}, and the constants $\kappa_{Y}$, $\kappa_{V}$, $\kappa_{Y,u}$ and $\kappa_{V,u}$ of \autoref{th:limit_laws_all} depend on the series of ends, which we know only through the bounds $\mathsf{E}^{\circ}\leq\mathsf{E}\leq\mathsf{W}\mathsf{A}$ and $\mathsf{A}\leq1+\mathsf{B}\mathsf{W}$. The constants $a$ and $a_{u}$ depend also on the series $\mathsf{C}^{(0)}$ and $\mathsf{C}^{(0)}_{u}$ of the connected graphs without bulbs, which we know only through the bound of \autoref{lem:bound_c0}, and $a_{u}$ depends also on the series $\mathsf{B}^{\mathrm{sym}}_{u}$.
To compute these constants, we would need a complete classification of extremal attachments; for $a$ and $a_{u}$, we would also need the enumeration of the connected graphs without bulbs, and, for $a_{u}$, the series $\mathsf{B}^{\mathrm{sym}}_{u}$.

\item We do not know an asymptotic formula for the number of graphs of pathwidth at most three.
For the labeled graphs of pathwidth at most three, the apex construction described in the Introduction gives $\liminf_{n\to\infty}(p_{n}/n!)^{1/n}\geq2\gamma\approx11.37$, where $p_{n}$ is the number of these graphs with $n$ vertices.

\item We do not know an asymptotic formula for the number of graphs of treewidth at most three either; for every fixed $k$, the algorithm of~\cite{ZouEtAl26} counts the labeled graphs of treewidth at most $k$ exactly.
For the growth constant of the labeled graphs of treewidth at most three, the apex construction gives the lower bound $2\delta\approx18.15$, where $\delta\approx9.0733$ is the growth constant of labeled series-parallel graphs \cite{BGKN07}.
For every $k\geq2$, lower and upper bounds for the number of labeled graphs of treewidth at most $k$ are given in \cite{BasteNS18}.
\end{itemize}

\section*{Acknowledgments}

This research started during 2017–2018, while the third author was visiting the first two authors at the Universitat Politècnica de Catalunya (UPC, Barcelona, Spain).
The research continued during numerous research visits until 2021. It was largely concluded in June 2021, during a one-week ``Research in Pairs'' meeting at the \emph{Centre International de Rencontres Mathématiques} (CIRM, Marseille). We are very grateful to CIRM for granting our Research in Pairs proposal and for providing an outstanding environment for research work. A part of the paper was already written before the meeting at CIRM, and the writing continued for several years after it. By 2024, most of the draft was already written (also, more than 90\% of the 241 drawings were already made before the meeting at CIRM). From the very beginning of our research, we intended the research, the writing, and the publishing to be slow, in the manner of ``slow research'', ``slow writing'', and ``slow publishing'', only \emph{pour l'amour de l'art}. The completion of the paper was recently accelerated by a moderate use of large language models, for polishing and finalizing the text and for checking the correctness of the proofs. This acceleration would not have happened without the final revision of the text with these models.\\

M. Noy was supported by the Spanish projects MTM2014-54745-P, MTM2017-82166-P, PID2020-113082GB-I00 and PID2023-147202NB-I00 (COCOA), by the Mar\'ia de Maeztu research grant MDM-2014-0445 (BGSMath), by the Severo Ochoa and Mar\'ia de Maeztu Program for Centers and Units of Excellence in R\&D (CEX2020-001084-M), and by the Marie Sk\l{}odowska-Curie RISE research network RandNET (MSCA-RISE-2020-101007705).

J. Ru\'e was supported by the Spanish projects MTM2014-54745-P, MTM2017-82166-P, PID2020-113082GB-I00, PID2023-147202NB-I00 (COCOA), and PCI2024-155080-2 (SRC-ExCo), by the Mar\'ia de Maeztu research grant MDM-2014-0445 (BGSMath), by the Severo Ochoa and Mar\'ia de Maeztu Program for Centers and Units of Excellence in R\&D (CEX2020-001084-M), by the Marie Sk\l{}odowska-Curie RISE research network RandNET (MSCA-RISE-2020-101007705).

D.M. Thilikos was supported by the ANR projects DEMOGRAPH (ANR-16-CE40-0028), ESIGMA (ANR-17-CE23-0010), ELIT (ANR-20-CE48-0008), and GODASse (ANR-24-CE48-4377), by the French-German Collaboration ANR/DFG Project UTMA (ANR-20-CE92-0027, DFG 446200270), and by the Franco-Norwegian projects PHC AURORA 2019 and PHC AURORA 2024-2025 (Projet n°\! 51260WL). Finally, D.M. Thilikos received government funding administered by the National Research Agency under the France 2030 program, with the reference number \href{https://doi.org/10.67599/ANR-24-RRII-0002}{ANR-24-RRII-0002}.


\newpage 

\appendix
\section{Minors of subdivided ladders}\label{sec:ladder_minors}

In this appendix we prove \autoref{lem:pw2_ladder_minors}: a graph $G$ belongs to $\Gcal$ if and only if $G$ is a minor of $L^{\mathsf{s}}_{r}$ for some integer $r\geq1$. We use the names $a_{j}$, $b_{j}$ and $s_{j}$ of the vertices of $L^{\mathsf{s}}_{r}$ given after its definition in \autoref{sec:preliminaries}.

\begin{proof}[Proof of \autoref{lem:pw2_ladder_minors}]
Suppose first that $G$ is a minor of $L^{\mathsf{s}}_{r}$.
The sets $\{a_{1},s_{1},b_{1}\}$ and, for $j=1,\ldots,r-1$, the sets $\{a_{j},b_{j},a_{j+1}\}$, $\{b_{j},a_{j+1},b_{j+1}\}$, $\{a_{j+1},s_{j+1},b_{j+1}\}$, in this order, form a path decomposition of $L^{\mathsf{s}}_{r}$ of width two.
So $L^{\mathsf{s}}_{r}\in\Gcal$. By \autoref{prop:pw2_obstructions}, $\Gcal$ is the class of graphs that do not contain any of the obstructions as a minor; therefore $\Gcal$ is closed under taking minors, and $G\in\Gcal$.

Suppose now that $G\in\Gcal$. If $G$ has no vertex, then $G$ is a minor of $L^{\mathsf{s}}_{1}$.
Otherwise, let $\langle X_{1},\ldots,X_{k}\rangle$ be a path decomposition of $G$ of width at most two.
For every $i\in[k-1]$, we insert between $X_{i}$ and $X_{i+1}$ the sets obtained from $X_{i}$ by removing, one by one, the vertices of $X_{i}\setminus X_{i+1}$, and then by adding, one by one, the vertices of $X_{i+1}\setminus X_{i}$; then we remove every set that is equal to the set before it.
We obtain a path decomposition $\langle R_{1},\ldots,R_{m}\rangle$ of $G$ of width at most two (every set inserted between $X_{i}$ and $X_{i+1}$ is contained in $X_{i}$ or in $X_{i+1}$, and the sets that contain a given vertex still have consecutive indices) such that, for every $i\in[m-1]$, one of $R_{i}$ and $R_{i+1}$ is obtained from the other by adding one vertex.

We define sets $P_{1},\ldots,P_{m}$ of size three with $R_{i}\subseteq P_{i}$, using new vertices, which we call \emph{dummy} vertices.
The set $P_{1}$ consists of $R_{1}$ and $3-|R_{1}|$ new dummy vertices. For $i\in[m-1]$:
if $R_{i+1}=R_{i}\setminus\{v\}$, then $P_{i+1}=(P_{i}\setminus\{v\})\cup\{d\}$, where $d$ is a new dummy vertex;
if $R_{i+1}=R_{i}\cup\{v\}$, then $|R_{i}|\leq 2$, so $P_{i}$ contains a dummy vertex $d$, and $P_{i+1}=(P_{i}\setminus\{d\})\cup\{v\}$.
Every dummy vertex belongs to $P_{i}$ for $i$ in an interval of $[m]$, and $P_{i}\cap V(G)=R_{i}$ for every $i\in[m]$.
Let $G'$ be the graph obtained from $G$ by adding the dummy vertices and by making the three vertices of each set $P_{i}$ pairwise adjacent; so $G$ is a subgraph of $G'$.
Then $\langle P_{1},\ldots,P_{m}\rangle$ is a path decomposition of $G'$, $|P_{i}|=3$ for every $i\in[m]$, and $|P_{i}\cap P_{i+1}|=2$ for every $i\in[m-1]$.
For $i\in\{2,\ldots,m\}$, let $w_{i}$ be the vertex of $P_{i}\setminus P_{i-1}$; by the definition of a path decomposition, it is not in $P_{1}\cup\cdots\cup P_{i-1}$. Every edge of $G'$ has both endpoints in some $P_{i}$, and, if $i$ is the smallest such index, then $i=1$, or one endpoint is $w_{i}$ and the other endpoint is in $P_{i-1}\cap P_{i}$.

We show that $G'$, and hence $G$, is a minor of $L^{\mathsf{s}}_{m+1}$.
We define the branch sets $Y_{v}$, $v\in V(G')$, in $L^{\mathsf{s}}_{m+1}$, column by column. Let $P_{1}=\{p,q,w_{1}\}$, where $P_{1}\cap P_{2}=\{q,w_{1}\}$ if $m\geq2$. We put $a_{1}$ and $s_{1}$ in $Y_{p}$, $b_{1}$ and $b_{2}$ in $Y_{q}$, and $a_{2}$ and $s_{2}$ in $Y_{w_{1}}$, and we set $t_{2}=w_{1}$ and $u_{2}=q$. For $i=2,\ldots,m$, the vertices $t_{i}$ and $u_{i}$ are the two vertices of $P_{i-1}\cap P_{i}$, with $a_{i}\in Y_{t_{i}}$ and $b_{i}\in Y_{u_{i}}$, and we treat the column $i+1$ as follows.
\begin{itemize}
\item If $i=m$ or $P_{i}\cap P_{i+1}=\{t_{i},u_{i}\}$: we put $a_{i+1}$ in $Y_{t_{i}}$, $s_{i+1}$ in $Y_{w_{i}}$ and $b_{i+1}$ in $Y_{u_{i}}$, and we set $t_{i+1}=t_{i}$ and $u_{i+1}=u_{i}$.
\item If $P_{i}\cap P_{i+1}=\{t_{i},w_{i}\}$: we put $a_{i+1}$ in $Y_{t_{i}}$, and $s_{i+1}$ and $b_{i+1}$ in $Y_{w_{i}}$, and we set $t_{i+1}=t_{i}$ and $u_{i+1}=w_{i}$.
\item If $P_{i}\cap P_{i+1}=\{u_{i},w_{i}\}$: we put $a_{i+1}$ and $s_{i+1}$ in $Y_{w_{i}}$, and $b_{i+1}$ in $Y_{u_{i}}$, and we set $t_{i+1}=w_{i}$ and $u_{i+1}=u_{i}$.
\end{itemize}
Every vertex of $L^{\mathsf{s}}_{m+1}$ is put in exactly one set $Y_{v}$. Every set $Y_{v}$ is non-empty: every vertex of $G'$ is $p$, $q$, $w_{1}$ or a vertex $w_{i}$ with $2\leq i\leq m$, and $Y_{w_{i}}$ contains $s_{i+1}$. In each of the three cases, $t_{i+1}=t_{i}$ if $t_{i}\in P_{i+1}$, and $u_{i+1}=u_{i}$ if $u_{i}\in P_{i+1}$. As the sets $P_{i}$ that contain a vertex $v$ have consecutive indices, $Y_{v}$ is $\{s_{i+1}\}$ (the first case, if $v=w_{i}$), or it consists of consecutive vertices of one of the paths $a_{1}\cdots a_{m+1}$ and $b_{1}\cdots b_{m+1}$ and of vertices $s_{j}$ adjacent to one of them; so $Y_{v}$ induces a connected subgraph. The edges between the vertices of $P_{1}$ are given by $s_{1}b_{1}$, $a_{1}a_{2}$ and $s_{2}b_{2}$. For $i\geq2$, the edges between $w_{i}$ and the vertices $t_{i}$ and $u_{i}$ are given by $a_{i+1}s_{i+1}$ and $s_{i+1}b_{i+1}$ in the first case, by $a_{i+1}s_{i+1}$ and $b_{i}b_{i+1}$ in the second case, and by $a_{i}a_{i+1}$ and $s_{i+1}b_{i+1}$ in the third case. So $G'$ is a minor of $L^{\mathsf{s}}_{m+1}$.
\end{proof}

\section{Computation of the closed forms}\label{sec:closed_forms}

We explain how the expressions of $\mathsf{B}(x)$ in \autoref{sec:exact_labelled_edges} and of $\mathsf{B}_{u}(x)$ in \autoref{sec:unlabelled_asymptotic_enumeration} are obtained from the generating functions of the cases of \autoref{sec:exact_counting}. The computation has three steps.
\begin{enumerate}[label=(\arabic*)]
\item At $y=1$, we write the series of \autoref{tab:labelled_basic_gf} that occur in the generating functions of the cases as rational functions of $x$ and $E=e^{x}$, and the corresponding series of the unlabeled case as rational functions of $x$. For this, we use $\seq(\genf{U})=1/(1-\genf{U})$, $\seq_{\geq1}(\genf{U})=\genf{U}/(1-\genf{U})$, $\mathsf{set}(x)=E$ and $\mathsf{set}_{\geq k}(x)=E-\sum_{j=0}^{k-1}x^{j}/j!$, and we simplify. The results are given below.
\item We substitute these rational functions in the generating function of each case, at $y=1$. In the unlabeled case, we use the generating functions of \autoref{lem:unlabelled_bulbs} for the eight cases listed there. Each case gives a rational function of $x$ and $E$ in the labeled case, and of $x$ in the unlabeled case.
\item We add these rational functions and the term $1$ of the trivial bulb over a common denominator, and we divide the numerator and the denominator by their greatest common divisor.
\end{enumerate}
Steps (2) and (3) consist of sums, products and divisions of polynomials with rational coefficients in the two variables $x$ and $E$, or in $x$ alone; we did them with computer algebra. As a check, the coefficients of the power series of the two results agree with the numbers of bulbs computed by brute force, with at most eight non-pole vertices for $\mathsf{B}(x)$ and at most seven for $\mathsf{B}_{u}(x)$ (\autoref{sec:computer_checks}).

\paragraph{Labeled case.}
Let $h=1-4xE^{2}+2x^{2}E^{3}$, the function \eqref{eq:rho_B}. At $y=1$,
\begin{align*}
&\genf{H}=xE, && \genf{H}_{1}=x(E-1), && \genf{S}=\frac{1}{1-xE},\\
&\genf{S}_{1}=\frac{xE}{1-xE}, && \genf{S}_{2}=\frac{x^{2}E^{2}}{1-xE}, && \genf{L}=2E-1,\\
&\genf{L}_{2}=2(E-1), && \genf{L}^{*}=2E-2-x, && \genf{P}=\frac{(2E-1)(1-xE)}{1-2xE^{2}},\\
&\genf{R}=\frac{xE(1-x)}{1-xE}, && \genf{R}_{1}=\frac{x(E-1)}{1-xE}, && \genf{R}_{2}=\frac{x^{2}E(E-1)}{1-xE},\\
&\genf{Z}^{*}=\frac{x^{3}E(E-1)^{2}}{2(1-xE)^{2}}, && \genf{D}_{2}=2(E-1)\genf{R}, && \genf{D}_{0}=x(E-1)+x^{2}E,\\
&\triangledown=\triangleup=\frac{(2E-1)xE}{1-xE}, && \square=\frac{(2E-1)x^{2}E^{2}}{(1-xE)^{2}}, && \genf{F}=\frac{(1-xE)^{2}}{h},\\
&\genf{F}_{1}=\frac{(2E-1)xE(1-xE)}{(1-2xE^{2})h}, && \genf{F}^{+}=\frac{(2E-1)xE(2-xE)}{h}, && \seq_{\geq1}(\genf{S}\genf{L}\genf{H})=\frac{(2E-1)xE}{1-2xE^{2}},
\end{align*}
and $\genf{Z}=\genf{R}+\genf{Z}^{*}$, $\genf{D}_{1}=\genf{R}_{1}$, $\genf{D}_{1}^{*}=\genf{R}_{2}$, $\genf{D}_{2}^{*}=\genf{D}_{2}-x\genf{H}$ (by \autoref{tab:labelled_basic_gf}, $\genf{D}_{2}^{*}=\genf{L}^{*}\genf{R}+xy^{2}\genf{R}_{2}=\genf{L}_{2}\genf{R}-xy^{2}\genf{H}$, as $\genf{L}^{*}=\genf{L}_{2}-xy^{2}$ and $\genf{R}_{2}=\genf{R}-\genf{H}$), $\genf{D}=\genf{D}_{1}+\genf{D}_{2}$ and $\genf{D}^{*}=\genf{D}_{1}^{*}+\genf{D}_{2}^{*}$. The other series in the generating functions of the cases, such as $\genf{Q}_{2}$ in Case~II, are sums of products of these series, of polynomials in $x$, and of the series $\mathsf{set}_{\geq k}(x)$. So the denominators in step~(2) are products of powers of $2$, $1-xE$, $1-2xE^{2}$ and $h$. After step~(3), the denominator is $8(1-xE)^{2}(1-2xE^{2})h$, and the numerator is $\sum_{k=0}^{10}p_{k}(x)E^{k}$, with the polynomials $p_{k}$ of \autoref{sec:exact_labelled_edges}. A greatest common divisor in $\mathbb{Q}[x,E]$ is determined only up to a non-zero constant factor; all coefficients of the polynomials $p_{k}$ are divisible by $4$, so the numerator and the denominator can both be divided by $4$, which gives the denominator $2(1-xE)^{2}(1-2xE^{2})h$.

\paragraph{Unlabeled case.}
Let $h_{u}=1-7x+9x^{2}-x^{3}$, the polynomial of \autoref{lem:unlabelled_singularities}. At $y=1$, the series of the unlabeled case are
\begin{align*}
&\genf{H}=\frac{x}{1-x}, && \genf{H}_{1}=\frac{x^{2}}{1-x}, && \genf{S}=\frac{1-x}{1-2x},\\
&\genf{S}_{1}=\frac{x}{1-2x}, && \genf{S}_{2}=\frac{x^{2}}{(1-x)(1-2x)}, && \genf{L}=\frac{1+x}{1-x},\\
&\genf{L}_{2}=\frac{2x}{1-x}, && \genf{L}^{*}=\frac{x(1+x)}{1-x}, && \genf{P}=\frac{(1+x)(1-2x)}{1-4x+x^{2}},\\
&\genf{R}=\frac{x(1-x)}{1-2x}, && \genf{R}_{1}=\frac{x^{2}}{1-2x}, && \genf{R}_{2}=\frac{x^{3}}{(1-x)(1-2x)},\\
&\genf{Z}^{*}=\frac{x^{5}}{2(1-x)}\Bigl(\frac{1}{(1-2x)^{2}}+\frac{1}{1-2x^{2}}\Bigr), && \genf{D}_{2}=\frac{2x^{2}}{1-2x}, && \genf{D}_{0}=\frac{2x^{2}}{1-x},\\
&\triangledown=\triangleup=\frac{x(1+x)}{(1-x)(1-2x)}, && \square=\frac{x^{2}(1+x)}{(1-x)(1-2x)^{2}}, && \genf{F}=\frac{(1-x)(1-2x)^{2}}{h_{u}},\\
&\genf{F}_{1}=\frac{x(1+x)(1-x)^{2}(1-2x)}{(1-4x+x^{2})h_{u}}, && \genf{F}^{+}=\frac{x(1+x)(2-3x)}{h_{u}}, && \seq_{\geq1}(\genf{S}\genf{L}\genf{H})=\frac{x(1+x)}{1-4x+x^{2}},
\end{align*}
and $\genf{Z}$, $\genf{D}_{1}$, $\genf{D}_{1}^{*}$, $\genf{D}_{2}^{*}$, $\genf{D}$ and $\genf{D}^{*}$ are given by the same formulas as in the labeled case; for instance, $\genf{D}_{2}^{*}=\genf{D}_{2}-x\genf{H}=x^{2}/((1-x)(1-2x))$. The series $(xy^{2})^{k}/(1-xy^{2})$ of \autoref{lem:unlabelled_bulbs} becomes $x^{k}/(1-x)$. In the eight cases of \autoref{lem:unlabelled_bulbs}, a series $\genf{U}(x^{2},y^{2})$ becomes $\genf{U}(x^{2})$, for instance $\genf{S}_{1}(x^{2})=x^{2}/(1-2x^{2})$ and $\genf{R}_{2}(x^{2})=x^{6}/((1-x^{2})(1-2x^{2}))$, and
\[
\seq\bigl((\genf{S}\genf{H})(x^{2},y^{2})\,\genf{L}\bigr)=\frac{(1-x)(1-2x^{2})}{1-x-3x^{2}+x^{3}}.
\]
So the denominators in step~(2) are products of powers of $2$, $1-x$, $1+x$, $1-2x$, $1-2x^{2}$, $1-4x+x^{2}$, $h_{u}$ and $1-x-3x^{2}+x^{3}$, where $1+x$ comes from $1-x^{2}$. After step~(3), the denominator is $(1-x)^{3}(1+x)(1-2x)^{2}(1-2x^{2})(1-4x+x^{2})\,h_{u}\,(1-x-3x^{2}+x^{3})$, and the numerator is the polynomial $p_{u}(x)$ of \autoref{sec:unlabelled_asymptotic_enumeration}.

\section{Computer checks}\label{sec:computer_checks}

We tested many statements of this paper by computer. This appendix describes these tests and how the numerical values of \autoref{sec:asymptotic_enumeration} and \autoref{sec:limit_laws} were computed. \autoref{sec:closed_forms} explains how the closed forms of $\mathsf{B}(x)$ and $\mathsf{B}_{u}(x)$ were computed. Programs that repeat these tests and computations are available at \url{https://www.lirmm.fr/~thilikosto/data/programs_pw2count/}.

\paragraph{Pathwidth.}
All tests of pathwidth use \autoref{prop:pw_layouts}. For a graph $G$ and an integer $k$, a program builds the sets $S\subseteq V(G)$ that can be obtained from the empty set by adding one vertex at a time, so that after each step at most $k$ vertices of the current set have a neighbor outside this set. These vertices form the support of the next vertex of a layout of $G$. So, by \autoref{prop:pw_layouts}, $\pw(G)\leq k$ if and only if $V(G)$ is one of these sets.

\paragraph{Obstructions.}
A program read the 110 graphs of \autoref{fig:obstructions} from the drawings of the figure. Each of them has pathwidth three, every graph obtained from it by deleting or contracting one edge has pathwidth at most two, and its number of vertices and its cyclomatic number agree with its code. In the proofs of \autoref{lem:block_two_poles} and \autoref{lem:two_non_apex_members}, the ten graphs and the twenty graphs obtained by the gluings described there are, up to isomorphism, the graphs of ${\bf obs}({\cal G})$ listed there.

\paragraph{Connected graphs with few vertices.}
A program generated all connected graphs of pathwidth at most two with at most ten vertices, and it computed their blocks, extremes, poles, bulbs, stems and attachments from the definitions. On the 7499 graphs with at least two and at most nine vertices, it checked the statements of \autoref{sec:stems_poles_bulbs} and of \autoref{sec:decomposing_graphs}, \autoref{lem:enhancement_one_block}, \autoref{lem:enhancement_two_blocks}, \autoref{lem:factorization_point}, and the injective map of the proof of \autoref{lem:bound_c0}. Except for the statements of \autoref{sec:stems_poles_bulbs}, it also checked them on the 33779 graphs with ten vertices.

\paragraph{Gluing.}
For \autoref{lem:gluing}, a program built 2977 random graphs by gluing abstract bulbs, abstract stems and abstract ends that satisfy the conditions of the lemma. Each of these graphs has pathwidth at most two, and its bulbs are exactly the given ones.
For \eqref{eq:gf_ddot_ck}, the program took all sequences $(T_{1},B_{1},T_{2},\ldots,B_{k},T_{k+1})$, $k\geq1$, of isomorphism classes of abstract stems and abstract bulbs with at most nine vertices in total (191305 sequences, with $k\leq8$), and glued the pieces of each sequence into a 2-graph $(G,p_{1},p_{k+1})$. Each of these 2-graphs has exactly one decomposition into such a sequence, the construction in the proof of \autoref{lem:gf_equalities} gives back the pieces, and, for every $k$ and every $n\leq9$, the number of labeled 2-graphs of $\ddot{\Ccal}^{(k)}$ with $n$ vertices is $n![x^{n}]\mathsf{W}(x)^{k+1}\mathsf{B}(x)^{k}$.
For the 31602 sequences with at most eight vertices, the numbers also agree when the edges are counted: the number of labeled 2-graphs and the number of isomorphism classes of 2-graphs of $\ddot{\Ccal}^{(k)}$ with $n$ vertices and $\ell$ edges are $n![x^{n}y^{\ell}]\mathsf{W}(x,y)^{k+1}\mathsf{B}(x,y)^{k}$ and $[x^{n}y^{\ell}]\mathsf{W}_{u}(x,y)^{k+1}\mathsf{B}_{u}(x,y)^{k}$, and these 2-graphs satisfy \autoref{obs:edge_bound}.

\paragraph{Basic objects.}
All connected graphs with at most seven vertices were sorted into the classes of objects of \autoref{tab:labelled_basic_gf} and \autoref{tab:unlabelled_basic_gf}. For every number of vertices and of edges, the numbers of labeled objects are the coefficients of the series $\genf{H}$, $\genf{J}$, $\genf{T}$, $\genf{W}$, $\genf{R}$, $\genf{R}_{1}$, $\genf{R}_{2}$, $\genf{Z}$ and $\genf{Z}^{*}$ of \autoref{tab:labelled_basic_gf}, and the numbers of isomorphism classes are the coefficients of the same series in the unlabeled case. For abstract stems, the agreement with $\mathsf{W}(x,y)$ and $\mathsf{W}_{u}(x,y)$ was also checked for eight vertices.

\paragraph{Bulbs.}
To generate abstract bulbs, a program starts from the two 2-graphs without non-pole vertices and adds non-pole vertices one at a time, each adjacent to a non-empty set of earlier vertices. It keeps the 2-graphs $(B,p_{1},p_{2})$ such that $\pw(B^{\triangle})\leq2$, and one 2-graph in each isomorphism class, where isomorphisms map $p_{1}$ to $p_{1}$ and $p_{2}$ to $p_{2}$. This gives every connected 2-graph $(B,p_{1},p_{2})$ with $\pw(B^{\triangle})\leq2$, because the non-pole vertices of $B$ can be ordered so that each of them has a neighbor among the poles and the earlier vertices, and deleting vertices does not increase the pathwidth. Among these 2-graphs, the program selects the abstract bulbs with \autoref{lem:bulb_characterization}. An abstract bulb with $n$ non-pole vertices has $n!/a$ labelings, where $a$ is the number of its automorphisms that fix both poles.

The numbers of labeled abstract bulbs with at most eight non-pole vertices, and the numbers of isomorphism classes of abstract bulbs with at most seven non-pole vertices, are the coefficients of $\mathsf{B}(x,y)$ and of $\mathsf{B}_{u}(x,y)$, for every number of non-pole vertices and of edges.

Each 2-bulb and each 3-bulb with at most eight non-pole vertices was put into a case of \autoref{sec:exact_counting} by the description of the case in the text, for every choice of the ${\bf B}$-paths and of their names that the text allows. For the 2-bulbs with at most eight non-pole vertices and for the 3-bulbs with at most seven non-pole vertices, all these choices give the same case. For every case, the numbers of labeled bulbs of the case with given numbers of non-pole vertices and of edges are the coefficients of the generating function of the case. Each of the 68 cases of Case~I contains bulbs with at most eight non-pole vertices, and no 2-bulb with at most eight non-pole vertices is in a configuration that Case~I excludes.

\autoref{obs:implant_lock}, \autoref{obs:implant_caterpillar}, \autoref{obs:doors_at_a_pole}, \autoref{obs:doors_at_both_poles} and \autoref{obs:three_bulb_implants} hold for the 53814 isomorphism classes of non-trivial abstract bulbs with at most seven non-pole vertices. For the same bulbs and for every cycle of the central block through the two poles, a program checked \autoref{lem:bpaths_choice}: every such cycle that satisfies the conditions of the lemma gives a choice of the ${\bf B}$-paths, and any two choices of the ${\bf B}$-paths are related by an automorphism as in \autoref{lem:bpaths_choice}(b), whose pairs of exchanged vertices are of kind (E1) or (E2) (\autoref{sec:central_block}). In the proofs of these five observations, the statements that a graph $H^{\triangle}$ contains a given graph of ${\bf obs}({\cal G})$ as a minor were verified by computer. In the example at the end of \autoref{sec:structure_of_bulbs}, the graph $B^{\triangle}$ has pathwidth three.

For each of the 82 cases of the classification, a program built random structures counted in the case, 738000 structures in total, with up to 179 non-pole vertices. Each of them satisfies the conditions of \autoref{lem:bulb_layout} with a layout built as in \autoref{sec:bulbs_converse}, which starts with $p_{2}$ and in which at most two vertices are active at each step, and, for those with at most 16 non-pole vertices, the test of pathwidth confirms that they are abstract bulbs. For each of these structures, a second program computed the ${\bf B}$-paths from their definition, by dynamic programming over the cycles of the central block through the two poles, and put the structure into a case by the descriptions of the cases. It did this for the choice of the ${\bf B}$-paths given by the construction and for three choices taken at random among all choices, each with the names of the ${\bf B}$-paths that the descriptions allow. For every structure, the two $(p_{1},p_{2})$-paths of the construction are a choice of the ${\bf B}$-paths, and each choice tested gives the case in which the structure was built.

\paragraph{Preliminaries.}
The construction in the proof of \autoref{lem:pw2_ladder_minors} was tested on 3000 random graphs that have a path decomposition into triangles and on 3000 random graphs of pathwidth at most two. An exact search shows that the 2-caterpillar of \autoref{fig:ladder_2caterpillar} is a minor of $L^{\mathsf{s}}_{r}$ if and only if $r\geq39$.

\paragraph{Numerical values.}
The numerical values of \autoref{sec:asymptotic_enumeration} were computed with floating-point arithmetic with 40 significant digits in the labeled case and 50 significant digits in the unlabeled case. They were computed from the closed forms of $\mathsf{B}(x)$ and $\mathsf{B}_{u}(x)$, and from the expressions of $\mathsf{W}(x)$ and $\mathsf{W}_{u}(x)$ in the proofs of \autoref{lem:labelled_singularities} and \autoref{lem:unlabelled_singularities}; in $\mathsf{W}_{u}(x)$, the sum over $i$ was stopped when its terms became smaller than $10^{-55}$. The numbers $\xi$, $\rho_{B}$, $\rho_{D}$, $\rho_{B_{u}}$ and $\rho_{D_{u}}$ were computed by iterative root finding in the equations that define them, and the zeros of $h_{u}(x)$ and of $1-x-3x^{2}+x^{3}$ as roots of polynomials. The derivatives $h'(\rho_{B})$ and $h_{u}'(\rho_{B_{u}})$ were computed by numerical differentiation, and $c_{B}$ and $c_{B_{u}}$ as the values of $(1-x/\rho_{B})\mathsf{B}(x)$ and $(1-x/\rho_{B_{u}})\mathsf{B}_{u}(x)$ at points close to $\rho_{B}$ and to $\rho_{B_{u}}$. The numerical facts used in the proofs, namely $h'(\rho_{B})\neq0$, $h_{u}'(\rho_{B_{u}})\neq0$, the positions of the other zeros of $h_{u}(x)$ and of the zeros of $1-x-3x^{2}+x^{3}$, and $\rho_{B_{u}}^{2}<\rho_{D_{u}}$, hold with a large margin; for example, $h'(\rho_{B})\approx-6.3745$ and $\rho_{B_{u}}^{2}\approx0.034887<0.169952\approx\rho_{D_{u}}$.

The constants of \autoref{th:limit_laws_connected} were computed with the formulas of the proof of this theorem. For this, $\mathsf{B}(x,y)$ and $\mathsf{B}_{u}(x,y)$ were evaluated as the sum of $y$ and of the generating functions of the 82 cases of \autoref{sec:exact_counting}, with the variable $y$ (in the unlabeled case, with the generating functions of \autoref{lem:unlabelled_bulbs}), and $\mathsf{W}(x,y)$ and $\mathsf{W}_{u}(x,y)$ with the series of \autoref{tab:labelled_basic_gf} and \autoref{tab:unlabelled_basic_gf}. The constants of the paragraphs ``Non-trivial bulbs'' and ``Edges of bulbs'' of \autoref{sec:limit_laws_proofs} were computed in the same way, from the equations $\mathsf{W}(x)(1+w\mathsf{B}^{\bullet}(x))=1$ and $\mathsf{I}(x,y)=1$ and from their unlabeled versions. The functions $\rho_{D}(y)$, $\rho_{D}(v)$, $\rho_{D_{u}}(y)$ and $\rho_{D_{u}}(v)$ were computed with 30 significant digits for $y$ and $v$ close to $1$, as roots of the equations $\mathsf{W}(x,y)\mathsf{B}(x,y)=1$, $v\mathsf{W}(x)\mathsf{B}(x)=1$ and of their unlabeled versions, and their derivatives at $1$ by numerical differentiation. In the unlabeled case, the formula of \autoref{lem:variability} gives the same values of the variances. We also compared the estimate of \autoref{lem:uniform_set_of_simple_pole}, for $g=1$ and some complex values of $\alpha$, with the numbers $[z^{n}]\exp(\alpha/(1-z))$.

\end{document}